%% file: main.tex
\documentclass[11pt,reqno,oneside]{amsart}
\usepackage[T1]{fontenc}
\usepackage[letterpaper,textwidth=6.55in,textheight=9.05in,centering]{geometry}
\usepackage{mathtools,amssymb,mathrsfs,booktabs,array,longtable,tabularx}
\usepackage{tikz}
\usetikzlibrary{shapes.geometric}
\newcommand{\DiamondYangian}{Y_{\hbar,\epsilon}(\widehat{\mathfrak{gl}_1})}
\newcommand{\DiamondToroidal}{U_{q,t}(\widehat{\widehat{\mathfrak{gl}_1}})}
\usepackage[colorlinks=true,linkcolor=red,urlcolor=magenta,
            citecolor=black,anchorcolor=blue,pdfencoding=auto]{hyperref}
\hypersetup{pdftitle={The Diamond of Integrability},pdfsubject={The Diamond of Integrability, version 2},pdfauthor={Peter Koroteev}}
\theoremstyle{plain}
\newtheorem{theorem}{Theorem}[section]
\newtheorem{proposition}[theorem]{Proposition}
\newtheorem{lemma}[theorem]{Lemma}
\newtheorem*{shufflelemma}{Lemma}
\newtheorem{corollary}[theorem]{Corollary}

\makeatletter
\newcommand{\dellproofanchor}[2]{\phantomsection
  \protected@edef\@currentlabel{\getrefnumber{#1}}\label{#2}}
\makeatother
\theoremstyle{definition}
\newtheorem{definition}[theorem]{Definition}
\newtheorem{example}[theorem]{Example}

\numberwithin{equation}{section}
\allowdisplaybreaks[2]
\title{The Diamond of Integrability}
\author{Peter Koroteev}
\date{\today}
\begin{document}
\begin{abstract}
Oper flags relate Bethe divisors to classical Hamiltonian levels in the nine type-$A$ systems with rational, trigonometric or elliptic dependence on positions and momenta. At the double-elliptic apex a parabolic modification on an Abelian surface recovers the cyclic flag and the scheme of separated points. For three or more particles we identify the generic centered levels locally with Lagrangian fibers of a generalized Kummer fibration. This description applies when the dual linear system contains a smooth irreducible curve. In every rank we prove formal commutativity of the left-normalized quantum modes introduced with Shakirov for generic independent shift and coupling. For generic framing their joint wave in the full-flag cyclic chamber is the normalized stationary affine Laumon elliptic genus. In the basis determined by the elliptic Pieri rule, the quantum current lies in the completed spherical double affine Hecke algebra. We construct a single current in the elliptic Hall algebra that realizes it in every rank. The two elliptic Ruijsenaars limits give a Pieri action on polynomials and a difference action whose Laumon eigenvalues are the coefficients of the normalized stationary full Wilson polynomial. For the elliptic Calogero-Moser pair we compute the centralizers in the given representations and the periods of the ordered kernel. For both ordinary elliptic systems permutation models describe the generic fixed-position fibers. At the four rational and trigonometric ovals we compare the polynomial representations and relate the Heckman-Opdam and symmetric Dunkl kernels by a filtered intertwiner.
\end{abstract}
\maketitle
\vspace*{\fill}
\input{figures/title-diamond}
\vfill
\clearpage
\begingroup
\hypersetup{linkcolor=black}
\makeatletter
\renewcommand{\tocsection}[3]{%
  \indentlabel{\@ifnotempty{#2}{\ignorespaces#1 \textcolor{red}{#2.}\quad}}#3}
\let\tocsubsection\tocsection
\makeatother
\tableofcontents
\endgroup
\setcounter{section}{-1}
\clearpage
\input{sections/introduction}
\input{sections/diamond}
\clearpage
\input{sections/oval-1-double-elliptic}

\clearpage
\input{sections/oval-2-dual-elliptic-rs}

\clearpage
\input{sections/oval-3-elliptic-rs}

\clearpage
\input{sections/oval-4-dual-elliptic-cm}

\clearpage
\input{sections/oval-5-trigonometric-rs}

\clearpage
\input{sections/oval-6-elliptic-cm}

\clearpage
\input{sections/oval-7-rational-rs}

\clearpage
\input{sections/oval-8-trigonometric-cm}

\clearpage
\input{sections/oval-9-rational-cm}

\clearpage
\input{sections/mirror-bispectral}

\appendix
\clearpage
\input{sections/appendix-theta}
\clearpage
\input{sections/appendix-apparency}
\clearpage

\input{references}
\end{document}

%% file: figures/title-diamond.tex
\begingroup
\definecolor{titleInk}{HTML}{263443}
\definecolor{titleEdge}{HTML}{74808B}
\definecolor{titleElliptic}{HTML}{50497E}
\definecolor{titleEllipticWash}{HTML}{F0EDF8}
\definecolor{titleMult}{HTML}{176566}
\definecolor{titleMultWash}{HTML}{E6F4F0}
\definecolor{titleAdd}{HTML}{8A5423}
\definecolor{titleAddWash}{HTML}{FAF0DF}
\def\titleOval#1#2#3#4#5#6{%
  \node[model,draw=#4,fill=#4Wash] (v#1) at (#2,#3)
    {\hyperref[sec:oval#1]{\shortstack[c]{%
        {\color{#4}\sffamily\small #1\kern.5em\bfseries #5}\\[1.5pt]
        {\color{titleInk}\small $#6$}}}};}
\noindent\makebox[\linewidth][c]{%
\begin{tikzpicture}[x=77pt,y=44.5pt,
    model/.style={ellipse,minimum width=124pt,minimum height=40pt,
      inner xsep=0pt,inner ysep=0pt,outer sep=.5pt,line width=.8pt},
    limit/.style={->,>=stealth,draw=titleEdge,line width=.65pt,
      shorten <=1.2pt,shorten >=1.2pt}]
  \titleOval{1}{0}{4}{titleElliptic}{DELL}{\mathcal E_p\times\mathcal E_x}
  \titleOval{2}{-1}{3}{titleMult}{dual eRS}{\mathcal E_p\times\mathbb C^\times_x}
  \titleOval{3}{1}{3}{titleElliptic}{eRS}{\mathbb C^\times_p\times\mathcal E_x}
  \titleOval{4}{-2}{2}{titleAdd}{dual eCM}{\mathcal E_p\times\mathbb C_x}
  \titleOval{5}{0}{2}{titleMult}{tRS}{\mathbb C^\times_p\times\mathbb C^\times_x}
  \titleOval{6}{2}{2}{titleElliptic}{eCM}{\mathbb C_p\times\mathcal E_x}
  \titleOval{7}{-1}{1}{titleAdd}{rRS}{\mathbb C^\times_p\times\mathbb C_x}
  \titleOval{8}{1}{1}{titleMult}{tCM}{\mathbb C_p\times\mathbb C^\times_x}
  \titleOval{9}{0}{0}{titleAdd}{rCM}{\mathbb C_p\times\mathbb C_x}
  \foreach \i/\j in {1/2,1/3,2/4,2/5,3/5,3/6,4/7,5/7,5/8,6/8,7/9,8/9}
    \draw[limit] (v\i) -- (v\j);
\end{tikzpicture}}\par
\endgroup

%% file: sections/introduction.tex
\section{Introduction}
\label{sec:introduction}

In the geometric Langlands correspondence, a flat bundle for the dual group $G^\vee$ on a curve plays the role of an eigenvalue for Hecke operators on the moduli stack of $G$-bundles. Beilinson and Drinfeld constructed such eigensheaves from the quantized Hitchin Hamiltonians when the flat bundle carries an oper structure \cite[\S0.2]{IntroBDHitchin}. On the marked projective line this spectral point of view leads to the problem of describing the joint eigenvalues of the Gaudin algebra. Place finite-dimensional irreducible $\mathfrak g$-modules at distinct points of $\mathbb A^1$ and reserve infinity for the outgoing weight. Here $\mathfrak g$ is simple. The singular vectors of weight $\nu$ form the multiplicity space of $V_\nu$ in the tensor product, equivalently the invariants after inserting $V_\nu^*$ at infinity. The joint characters of the full Gaudin algebra on this space correspond to monodromy-free opers for the Langlands dual group on $\mathbb P^1$. These are flat connections with a transverse flag and regular singularities at the sites and infinity, with residues prescribed by the weights. The correspondence forgets multiplicities \cite[Corollary~3.3]{IntroRybnikov}. Simplicity for generic sites is a further result \cite[Corollary~3.4]{IntroRybnikov}. An additional horizontal flag, called a Miura structure, expresses the oper in terms of Bethe roots on the nondegenerate locus \cite{HistFFR,IntroFrenkel}.

The higher Hamiltonians matter even at two sites. For $\mathfrak g=\mathfrak{sl}_3$ the bracket and the traceless Jordan product give two independent equivariant maps $\mathfrak g\otimes\mathfrak g\to\mathfrak g$. The quadratic Gaudin Hamiltonians are multiples of the split Casimir. It is half the difference between the total Casimir and the sum of the two individual Casimirs, so it has the same eigenvalue on both adjoint summands.

In \cite[\S\S1.2, 2--3]{Zoo}, Zeitlin and the author asked how this spectral description changes when parallel transport is taken over a finite step. On the affine line the step may be an additive translation or a dilation. The corresponding difference opers describe the XXX and XXZ Bethe equations, respectively. In the canonical type-$A$ examples a second set of coordinates on the same oper space has a classical many-body interpretation. This brings a question about the spectrum of a commutative algebra into contact with the following intersection problem.

Consider a system of $N$ interacting particles on a line. Suppose that its positions are known at one instant and that one has measured a complete set of conserved quantities. Which momenta are compatible with these measurements? On the regular part of a complex integrable system the conserved quantities pick out a Lagrangian submanifold of the phase space. The specified positions pick out a second one. The allowed momenta are the points of their intersection. For the Calogero-Moser and Ruijsenaars-Schneider systems, there are choices of these two submanifolds for which their intersection also describes the spectrum of a quantum spin system. One can then find the eigenvalues of commuting quantum operators by solving a classical inverse problem. A direct instance for the inhomogeneous XXX chain and the rational Ruijsenaars system was obtained in \cite{IntroGZZ}.

The geometric question is why the two problems have the same solutions. The answer in the rational and trigonometric examples involves a third object, a differential or difference equation equipped with two flags. One flag records how a cyclic section and its successive derivatives or translates generate a vector bundle. The other flag consists of invariant subspaces of the connection. Their relative position gives the Bethe roots. The Wronskian of the cyclic section gives the classical Hamiltonian equations.\footnote{By a slight abuse of terminology, we use ``Wronskian'' throughout for determinants formed either from successive covariant derivatives or from successive translates transported to the same fiber.} In this description both sides of quantum/classical duality are exact at a fixed coupling. Taking a semiclassical limit of a quantum many-body operator is a different operation, with a separate role in the diamond.

The classification in \cite{IntroReview} arranges the Calogero-Ruijsenaars family into nine ovals according to the dependence of its Hamiltonians on positions and momenta. Why are there three possibilities for each variable? The particle interactions use differences of positions, so the curve carrying a position must admit translation and subtraction. Over $\mathbb C$ a smooth connected one-dimensional algebraic group is the additive line $\mathbb G_a$, the multiplicative line $\mathbb G_m$, or an elliptic curve $E$. A rational function on $\mathbb G_a$ gives rational dependence on the additive coordinate. On $\mathbb G_m$ a rational function pulls back under the exponential to a trigonometric function, and on $E$ a meromorphic function lifts to a doubly periodic one. The same choice can be made for the momentum dependence. For example, elliptic Calogero-Moser has elliptic interactions and a quadratic kinetic energy. Elliptic Ruijsenaars uses multiplicative momenta, and in the double-elliptic system both dependences are elliptic \cite[Fig.~1]{KS}.

Along the diagonal $6\to8\to9$ the kinetic energy stays quadratic
as the Calogero-Moser potential degenerates from elliptic to
trigonometric and then to rational. In additive coordinates on the
cover, the positive roots of type $A_{N-1}$ evaluate on the particle
positions as $x_i-x_j$ for $i<j$. Olshanetsky and Perelomov extended the
Calogero-Moser construction to other root systems by summing the
potential over positive roots \cite{HistOPClassical,HistOPHamiltonians}.
Their reviews \cite{HistOPClassicalReview,HistOPQuantumReview} develop
the classical and quantum theories in this common framework.

One can see the same three curves by applying three equivariant cohomology functors to a point. For $T=\mathbb C^\times$, ordinary cohomology gives $H_T^*(\mathrm{pt};\mathbb C)=\mathbb C[u]$, where $u$ is the first Chern class of the weight-one line. Equivariant $K$-theory gives $K_T(\mathrm{pt})\otimes\mathbb C=\mathbb C[X^{\pm1}]$, where $X$ is its character. With an elliptic curve $E$ fixed, equivariant elliptic cohomology gives the structure sheaf on $E$. In a localization formula the Euler factor of this same line is respectively $u$, $1-X^{-1}$, or a theta section with a simple zero at the identity of $E$. Thus the choice of functor changes both the parameter space and the geometric meaning of the factors in the equations. In the elliptic case the line bundles of the theta sections must agree before two products can be equated \cite[\S\S1.1, 2]{IntroAO}.

There is a further question even when all eigenvalues are known.
Which operators move us from one eigenspace to another? At the
trigonometric Ruijsenaars oval, multiplication by the first elementary
symmetric function adds a box to a Macdonald polynomial, with a
coefficient depending on the row. The commuting Hamiltonians measure
the row lengths. Both operations take place in a single representation
of the double affine Hecke algebra
\cite{LowCheKZ,LowCheMac,LowCheBook,MacdonaldBook}. The two ways
of making one coordinate additive lead to two realizations of the
same degenerate algebra. The difference equation in one set of
variables and the differential equation in the other are then
equations for one kernel.

\looseness=-1 At the elliptic Ruijsenaars ovals, a box changes the line bundle
of the coefficient as well as the weight. This brings the
representation theory back to the geometry of the flags. An
elementary modification of a sheaf on the multiple curve $y^N=0$
acts on point classes by changing a row and on tautological
functions by shifting a particle. Pairing the two kinds of classes
reverses the order of operators. Exchanging the two directions of
the toroidal algebra asks for more. We will see that even the
choice between a formal parameter and a point on an elliptic curve
changes the answer to this question.

The double-elliptic current raises a question about the spherical
part of this action. Can one construct the Hamiltonians before fixing
the particle number? At fixed rank let $e_t$ project onto the trivial
representation of the finite Hecke algebra. The elliptic Pieri rule
gives a change of basis $J$ from Macdonald polynomials to the dual
elliptic polynomials with a specified normalization. In this basis
each coefficient of the current belongs to the ordinary spherical
double affine Hecke algebra $e_t\mathscr H e_t$ completed in $p$ and
$\omega$ (Theorem~\ref{thm:dell-spherical-current}).

The key to varying the rank is to index a minor by the columns
omitted from a consecutive interval. At each power of $p$ the size
of the resulting determinant is bounded independently of $N$.
Theorem~\ref{thm:dell-hall-current} constructs the current in the
level-zero elliptic Hall algebra in this way. Its coefficient of
$p^k\omega^\ell v^j$ vanishes for $j<-\ell$. Otherwise a single
particle representation of rank at least $\max(1,2k+2\ell+j)$
distinguishes it from any other expression of the same bounded cost
(Lemma~\ref{rp:miki:sep}). The limits $p=0$ and
$\omega=0$ recover the two elliptic Ruijsenaars families. At their
intersection the current generates the Macdonald operators.

What takes the place of the polynomial flag when one or both of the particle variables acquire two periods? The four rational and trigonometric ovals admit a common construction from opers \cite{Zoo}. This paper follows that construction into the elliptic part of the diagram. The results hold in type $A$ for arbitrary rank, with different choices of spectral data on the elliptic curves and at the double-elliptic surface. At the apex, the coefficients of the top Wronskian cut out the generic centered Lagrangian fibers under the hypotheses of Corollary~\ref{cor:dell-centered-integrability}. A marked minor scheme gives separated coordinates on its regular chart (Theorem~\ref{thm:dell-retained-darboux}). Theorem~\ref{thm:dell-full-quantum} proves that the double-elliptic Hamiltonians commute in every rank for generic independent shift and coupling. At generic framing, Theorem~\ref{thm:dell-all-rank-laumon} identifies their unique normalized formal joint wave in the full-flag cyclic chamber with the stationary affine Laumon elliptic genus. For ordinary elliptic Ruijsenaars at generic shift, coupling, and spectral weights, the affine Laumon series and the normalized stationary full Wilson polynomial determine the joint wave and its energies in the homogeneous cyclic chamber (Theorems~\ref{thm:ers-laumon-all-ranks} and~\ref{thm:ers-wilson-all-ranks}). For dual elliptic Ruijsenaars the elliptic Pieri rule instead gives a joint polynomial basis (Theorem~\ref{thm:dual-all-rank-pieri}). Scaling its interlacing partitions to real spectral labels gives the joint wave of dual elliptic Calogero-Moser and its $N-1$ independent relative energies (Theorem~\ref{thm:oval-four-joint-wave}).

How much of the ordering survives when the spectral values coincide?
At the rational Ruijsenaars oval the joint polynomial eigenspace of
the elementary symmetric functions of the translations at the constant
character is the regular representation of $S_N$ for regular coupling.
Only its invariant line is visible on symmetric polynomials
(Corollary~\ref{low:7-harmonics}).
For the elliptic Calogero-Moser pair we retain the entire finite scheme
of orderings, including its derivatives at collisions. For generic marks
the degree-$N$ theta products generate every ordering fiber. Yet on an
Abel fiber $\mathbb P^{N-1}$ with $N\ge2$ any fixed choice of $N!$
products that gives a basis somewhere degenerates along a divisor of
degree $N\,N!/2$ (Proposition~\ref{rep:46-frame-divisor}). Thus the
ordered transform requires local choices of basis. For three particles
a fixed basis degenerates even at some divisors with distinct points.

The companion repository\footnote{\hypersetup{urlcolor=black}\href{https://github.com/peterkoroteev-max/diamond-of-integrability/tree/3fc7edf548f8ad7a6b8331896e746c7aff7cf0c8}{\nolinkurl{https://github.com/peterkoroteev-max/diamond-of-integrability/tree/3fc7edf548f8}}} at commit \texttt{3fc7edf548f8} contains the v1 manuscript and the calculation files for this revision. The manifest is \texttt{ancillary/SHA256SUMS}. From the repository root, run \texttt{python3 -B ancillary/spherical/verify.py} to reproduce the selected finite checks. The accompanying guide \nolinkurl{ancillary/VERIFICATION-v2-r4.md} gives the individual commands for Sections~\ref{sec:oval2} and~\ref{sec:oval3}. It distinguishes exact calculations at a fixed order from sample evaluations. The general proofs of the Pieri rule and the Laumon eigenfunction equation are independent of these checks.

\subsection{Bethe roots, apparent poles and classical levels}
The simplest calculation already explains why two flags are useful. Take distinct points $a_1,\ldots,a_s$ on the affine line, with nonnegative integral weights $m_j$, and an ordered set of distinct roots $t_1,\ldots,t_d$ away from them. Let $c$ be a constant and set
\[
 b(u)=c+\sum_{i=1}^d\frac{1}{u-t_i}
          -\frac12\sum_{j=1}^s\frac{m_j}{u-a_j},\qquad
 \mathcal D=(\partial_u+b)(\partial_u-b).
\]
The right factor singles out a solution line of the second-order equation $\mathcal D\psi=0$. At $t_i$ write $b(u)=(u-t_i)^{-1}+b_0+O(u-t_i)$. Then $b'+b^2=2b_0/(u-t_i)+O(1)$. Requiring the coefficients of the scalar equation to be holomorphic there gives
\[
 \sum_{j=1}^s\frac{m_j}{t_i-a_j}
 -2\sum_{\ell\ne i}\frac{1}{t_i-t_\ell}=2c,
 \qquad 1\le i\le d.
\]
These are the rational $\mathfrak{sl}_2$ Gaudin Bethe equations. In the determinant-one frame with ordered exponents $(g_1,g_2)=(c,-c)$, the difference $g_2-g_1$ in Section~\ref{sec:oval9} is $-2c$. The points $a_j$ remain singularities of the oper. The points $t_i$ record the zeros of the chosen horizontal solution after its prescribed powers at the $a_j$ have been removed. Thus a point visible in a first-order factor can disappear from the differential equation obtained by multiplying the factors. This is the local calculation behind the relation between Gaudin eigenvalues, opers and the choice of a Miura flag \cite{IntroBD,IntroFrenkel}.

In higher rank, one follows the first $i$ horizontal solutions through their Wronskians. A simple zero of a partial Wronskian appears in two neighboring first-order factors of the scalar oper. Cancellation couples roots of neighboring colors, with the Cartan matrix of type $A$ supplying their multiplicities. For a difference equation, elimination at a root and at its translate takes the place of the residue calculation. The resulting bilinear relation between a principal minor, an adjacent minor, and the principal minors of the two neighboring sizes is the $QQ$-system. The relation follows from a determinant identity. Its converse, the reconstruction of a single cyclic section producing all the minors, is a geometric assertion about the allowed sections of a bundle. For polynomial $q$-opers it is a starting point of the $q$-Langlands description of the Bethe ansatz \cite{IntroKSZ,IntroFKSZ}.

One can see the other use of the determinant on the multiplicative line. Choose a diagonal twist with distinct eigenvalues $x_i$, a step $q$, and affine components $s_i(u)=u-p_i$ of the cyclic section. The entries of the full matrix, in row $i$ and column $j$ with $0\le j<N$, are
\[
 x_i^{\,j}s_i(q^j u)=(q x_i)^j u-p_i x_i^j .
\]
Let $V(y)_{ij}=y_i^j$, $P=\operatorname{diag}(p_i)$, and let $a_j$ now denote the simple sites of this canonical $N$-site problem. Prescribing the top wedge amounts to
\[
 \frac{\det\!\left(uV(qx)-P V(x)\right)}{\det V(qx)}
  =\det(uI-L)=\prod_{j=1}^N(u-a_j),
 \qquad L=P V(x)V(qx)^{-1}.
\]
The matrix $L$ is the trigonometric Ruijsenaars matrix in interpolation coordinates \cite[\S 2.3]{Zoo}. With $x_i$ fixed, this polynomial identity specifies the unknown $p_i$ by all its coefficients. In the very same matrix, the zeros of the proper minors solve the nested XXZ equations. It is useful to keep the two kinds of zeros distinct even when their degrees agree. A zero of $s_i$ determines one coordinate of a particle, whereas a zero of a proper determinant measures the incidence of two subspaces.

\subsection{Sites and twists from the geometry of the flag variety}
A geometric source of the correspondence at the middle oval is the cotangent bundle $X=T^*\operatorname{Fl}(\mathbb C^N)$ of the variety of complete flags. Scaling the coordinate lines in $\mathbb C^N$ gives equivariant parameters $a_1,\ldots,a_N$. The flag variety also has $N-1$ elementary curve classes, and their degrees in curve counts are weighted by $N-1$ K\"ahler parameters. Up to choices of central scalar and orientation, these can be written as successive ratios of the twist eigenvalues $x_i$. A further torus scales the cotangent fibers and supplies the anisotropy parameter. Already at the level of dimensions this gives the two independent sets of data required for a particle level and a fixed-position slice.

Quantum multiplication deforms the ordinary product of classes by counting curves or quasimaps of positive degree. For Nakajima varieties, the equivariant cohomology carries a Yangian action, and the quantum divisor operators are expressed in terms of its commuting operators \cite{IntroMO}. In the type-$A$ quantum $K$-theoretic example the eigenvalues of quantum tautological classes are symmetric functions of Bethe roots. For $T^*\operatorname{Fl}(\mathbb C^N)$ the resulting algebra also has a presentation by the trigonometric Ruijsenaars level equations \cite{IntroKPSZ}. Localization at generic parameters permits one to read this algebra as functions on the corresponding finite intersection. This accounts for a feature of the flag determinant above. The sites and the ratios of the twists have different geometric origins even though a reflection in the diamond can interchange their spectral roles.

Quasimap vertex functions provide actual functions of the K\"ahler variables. In suitable flag examples their difference equations realize the relation between the quantum Knizhnik-Zamolodchikov equations and the quantized trigonometric Ruijsenaars Hamiltonians \cite{IntroQKZ}. The quantization of the classical phase space also brings in the spherical double affine Hecke algebra. For type $A$ its commutative specialization admits a description by a multiplicative Calogero-Moser space \cite{IntroOblomkov}. These results explain why the same diagram occurs in enumerative geometry and representation theory. The finite-rank oper fixes the classical particle level. Quantizing the momenta gives equations on wavefunctions, and the flag examples let us identify their eigenvalues in terms of equivariant weights. The choice of wave matters when following those equations along the diamond. For example, the polynomial chamber at dual elliptic Ruijsenaars gives a basis indexed by all partitions of length at most $N$. For ordinary elliptic Ruijsenaars we identify the stationary affine Laumon wave with the formal chamber eigenfunction in every rank. The proof compares the two waves along each simple root and determines their common coefficients even where several chamber boundaries meet. We explain these two spectral problems in Sections~\ref{sec:quantum-2} and~\ref{sec:quantum-3}.

\subsection{Gauge theory and three-dimensional mirror symmetry}
In the Bethe/gauge correspondence, the critical-point equations of the effective twisted superpotential describe supersymmetric vacua and take the form of Bethe equations. The choice of logarithmic branches records the integral ambiguity in writing these equations in additive form \cite{IntroGauge}. In the flag example the two sets of parameters have a physical interpretation as masses and Fayet-Iliopoulos parameters. How does the gauge theory exchange the sites of the spin chain with its twists?
Consider $N$ coincident D3-branes in type IIB string theory. Their
low-energy worldvolume theory is four-dimensional $\mathcal N=4$
$\mathrm{U}(N)$ Yang-Mills theory. A fundamental string ending on the stack
supplies an electric probe, whose worldline inserts a Wilson line.
A D-string ending on the same stack supplies the magnetic probe for
an 't~Hooft line. Type IIB $S$-duality preserves the D3-branes and
exchanges the two strings. On the worldvolume it acts on the
complexified gauge coupling and the Abelian electric and magnetic
charges by
\[
 \tau_{\rm YM}=\frac{\theta_{\rm YM}}{2\pi}
                   +\frac{4\pi i}{g_{\rm YM}^2}
 \ \longmapsto\ -\frac{1}{\tau_{\rm YM}},\qquad
 (n_{\rm e},n_{\rm m})\ \longmapsto\ (n_{\rm m},-n_{\rm e})
\]
in one choice of orientation. Thus at zero theta angle a weakly
coupled electric theory has a strongly coupled magnetic description.
For a non-Abelian group $G$ the electric weights and magnetic coweights
are interchanged, so the dual gauge group is the Langlands dual
$G^\vee$. In type $A$, $\mathrm{SU}(N)$ is paired with $\mathrm{PSU}(N)$, while $\mathrm{U}(N)$
is self-dual \cite{IntroHW,IntroGW}.

Gaiotto and Witten made this exchange local by studying the theory on
a half-space. For example, let $N>1$ D3-branes end on a single
NS5-brane. The gauge field obeys Neumann boundary conditions. Its
$S$-dual has the same D3-branes ending on a single D5-brane. If $y$
is the distance to the boundary, three adjoint scalars have a Nahm
pole $X_i(y)\sim\rho(t_i)/y$. Here $t_i$ generate $\mathfrak{su}(2)$
and $\rho$ is its irreducible $N$-dimensional representation.
The residue remembers how many D3-branes end together
\cite[(4.8)--(4.10)]{IntroGWBoundary}. A different
example is the dual of ordinary Dirichlet boundary conditions. In
this case the dual bulk gauge field couples to a three-dimensional
boundary theory \cite[\S\S3.3.1, 4.1.1]{IntroGW}.

To put the change of frame at an interface, Gaiotto and Witten let
the coupling vary across space, from weak on the left to strong on
the right. Applying $S$ on the right gives two weakly coupled bulk
theories joined by a three-dimensional wall $W$ that preserves eight
supercharges \cite[Fig.~45]{IntroGW}. For $\mathrm{U}(1)$ the wall action
contains $(2\pi)^{-1}\int_W A_R\wedge dA_L$, where $A_L,A_R$ are
the gauge fields on the two sides. Variation with respect to either
field gives the magnetic flux of the other as the corresponding
electric current \cite[(4.5)]{IntroGW}. For $\mathrm{U}(N)$ the wall theory is
$T[\mathrm{U}(N)]$. Its interacting sector has the linear quiver with gauge
nodes $\mathrm{U}(1),\ldots,\mathrm{U}(N-1)$ and $N$ fundamental flavors at the last
node. One bulk gauge field couples to the Higgs-branch symmetry and
the other to the Coulomb-branch symmetry. In the brane construction,
the D5 positions give flavor masses and relative NS5 positions give
Fayet-Iliopoulos parameters. Exchanging the fivebranes therefore
exchanges the two parameter sets. This is three-dimensional mirror
symmetry on the wall \cite{IntroHW,IntroGW,IntroGK}.

The wall continues to organize the spectral problem after giving the
adjoint hypermultiplet a mass $m$, the deformation of the bulk theory
known as $\mathcal N=2^*$. In a chosen complex structure, compactification
on a circle of radius $R$ gives the moduli space of flat $\mathrm{GL}(N)$ connections
on a once-punctured torus with prescribed puncture monodromy. With
$\eta=e^{\pi Rm}$, let $M$ and $T$ denote the holonomies of two oriented
cycles meeting once. For generic $m$ the commutator $MTM^{-1}T^{-1}$ is
semisimple. Its eigenvalues are $\eta^{-2}$ with multiplicity $N-1$
and $\eta^{2N-2}$ with multiplicity one. Consequently the flatness
condition takes the form
\[
                 \operatorname{rank}(\eta MT-\eta^{-1}TM)=1 .
\]
Diagonalizing $M$ makes $T$ the trigonometric Ruijsenaars Lax matrix.
Diagonalizing the other holonomy gives the second particle description.
Choose oriented cycles $A,B$ with intersection number $+1$. The
mapping class $S:(A,B)\mapsto(B,-A)$ of the once-punctured torus acts by
\begin{equation*}
 (M,T)\longmapsto(T,M^{-1}),\qquad
 [T,M^{-1}]=M^{-1}[M,T]M .
 \tag{$S$}\label{eq:punctured-torus-S}
\end{equation*}
Thus $S$ preserves the puncture conjugacy class, and the Wilson
character $\operatorname{tr}_{\wedge^r}M$ becomes
$\operatorname{tr}_{\wedge^r}T$, the $r$th spectral coefficient of
the Lax matrix in the $M$-diagonal frame. In the mirror convention for the quiver,
one also reflects the interval and exchanges the two sets of scalar
fields. The resulting map interchanges $M$ and $T$ and inverts
$\eta^2$. A half-BPS boundary
condition gives a Lagrangian in this moduli space. Putting the theory
on an interval with two such ends gives the intersection of Lagrangians
with which we opened the paper \cite[\S\S2--3]{IntroGK}.

For the complete flag, write $a_i$ for the exponentiated flavor masses
and $\xi_i/\xi_{i+1}$ for the exponentiated Fayet-Iliopoulos parameters.
We keep the common central character when using $\mathrm{GL}(N)$ coordinates.
In the XXZ equations the $a_i$ are sites and the $\xi_i$ give the
diagonal twist. The corresponding two descriptions of the same vacuum
in the interpolation convention of Section~\ref{amsframe:lower-mirror} are
\[
\begin{aligned}
 \text{magnetic frame}\quad &x_i=\xi_i, &
         \det(uI-L_{\rm mag})&=\prod_i(u-a_i),\\
 \text{electric frame}\quad &x_i^\vee=a_i, &
         \det(uI-L_{\rm el})&=\prod_i(u-\xi_i).
\end{aligned}
\]
Thus a parameter fixing a position in one frame fixes an eigenvalue in
the other. At the central oval this gives both the self-duality of tRS
and the bispectral exchange of sites and twists for the full-flag XXZ
problem \cite{IntroGK,IntroKZMirror,IntroReview}.

The wall also gives a wavefunction. Let $Z(a,\xi;\eta)$ be the
partition function of the mass-deformed wall theory on the squashed
three-sphere. Here $\eta$ is the equivariant mass parameter and $q_{\rm s}$
is the multiplicative quantum shift. In the
normalization of Bullimore, Kim and the author, the two families of
trigonometric Ruijsenaars operators obey the bispectral equations
\[
\begin{aligned}
 \mathsf T_r^{(\xi)}(\eta)\,Z
       &= e_r(a_1,\ldots,a_N)\,Z,\\
 \mathsf T_r^{(a)}(q_{\rm s}^{1/2}/\eta)\,Z
       &= e_r(\xi_1,\ldots,\xi_N)\,Z,\qquad 1\le r\le N .
\end{aligned}
\]
The superscript specifies the variables shifted. The eigenvalue is the
Wilson character in $\bigwedge^r\mathbb C^N$ on the opposite side of
the wall. The quantum factor $q_{\rm s}^{1/2}$ in the reflected mass
parameter tends to one in the classical limit
\cite[\S3.4, especially (3.23)--(3.30)]{QEllBKK}. Coupling a surface
defect to the five-dimensional bulk leads to elliptic Ruijsenaars
operators. The two-particle $S$ transformation computed in
\cite[\S\S4.5--4.7]{QEllBKK} is an elliptic example of the same question.

\smallskip\noindent\textbf{The ITEP table.}
The Seiberg-Witten integrable system of a gauge theory with an
adjoint hypermultiplet remembers how many directions have been
compactified. In four dimensions the particle momenta are additive.
A circle compactification of the five-dimensional theory makes the
momenta multiplicative, and a two-torus in six dimensions makes their
dependence elliptic. At finite gauge coupling the positions can
already be elliptic in four dimensions. These two periodicities are the
axes of the \emph{ITEP table}, named for the Institute for Theoretical
and Experimental Physics and discussed in Mironov's lectures
\cite{IntroITEP,DualCMBMMM}. The diamond is this table drawn with its
doubly elliptic cell at the top. In the gauge-theory form of
\cite[Fig.~1]{KS}, the entries and our oval numbers are as follows.
\begin{center}\small
\renewcommand{\arraystretch}{1.2}
\begin{tabular}{@{}l|c|c|c@{}}
\hline
 & \multicolumn{3}{c@{}}{Position dependence}\\
\cline{2-4}
Momentum dependence & Rational & Trigonometric & Elliptic\\
\hline
Rational
 & \shortstack{9.\ rCM\\$2$d $(2,2)$ quiver}
 & \shortstack{8.\ tCM\\$2$d $(2,2)^*$ quiver}
 & \shortstack{6.\ eCM\\$4$d $\mathcal N=2^*$, $2$d defect}\\[5pt]
Trigonometric
 & \shortstack{7.\ rRS\\dual of~8}
 & \shortstack{5.\ tRS\\$3$d $\mathcal N=2^*$ quiver}
 & \shortstack{3.\ eRS\\$5$d $\mathcal N=1^*$, $3$d defect}\\[5pt]
Elliptic
 & \shortstack{4.\ dual eCM\\dual frame of~6}
 & \shortstack{2.\ dual eRS\\dual frame of~3}
 & \shortstack{1.\ DELL\\$6$d $(1,0)^*$, $4$d defect}\\
\hline
\end{tabular}
\end{center}
In the last column the two dimensions refer to the bulk and a
codimension-two defect. At~1 the bulk is the mass-deformed
six-dimensional theory on $\mathbb R^4\times T^2$ and the defect
wraps $\mathbb R^2\times T^2$. Its K\"ahler parameters are particle
coordinates $x_i$, and the bulk Coulomb parameters label eigenvalues.
In the conventions of \cite[\S4]{KS}, $w$ is the elliptic parameter of the
compactification torus, $p$ counts bulk instantons, and $t$ records
the adjoint mass. Theorem~\ref{thm:dell-all-rank-laumon} proves that the
normalized defect instanton partition function in the Nekrasov-Shatashvili
limit gives a formal DELL joint eigenfunction in every rank at generic
framing and coupling, as proposed in \cite[Conj.~1.2]{KS}. For two particles the bulk elliptic
$qq$-character determines the chamber energy to all orders in both
elliptic parameters (Proposition~\ref{prop:dell-folded-wilson}).
Its folded residues give the coefficients of the normalized particle
wave. Theorem~\ref{thm:dell-rank-two-laumon} identifies those
coefficients with the full-flag genus at generic coupling. Sending $w$ to zero gives the elliptic
Ruijsenaars system of the five-dimensional theory on
$\mathbb R^4\times S^1$ with a three-dimensional defect. Shrinking
the remaining circle at fixed additive mass gives elliptic
Calogero-Moser and a surface defect in four dimensions
\cite{QEllBKK,QUpInoz}.

Sending $p$ to zero instead removes positive bulk instanton sectors.
For~3 this exposes the three-dimensional mass-deformed flag quiver
at~5. Its circle reduction gives the two-dimensional
$\mathcal N=(2,2)^*$ quiver at~8. Taking the additive position limit
gives the rational $\mathcal N=(2,2)$ quiver entry at~9.
From~1 the same weak-coupling limit gives~2, which retains elliptic
momentum dependence. Making its positions additive gives~4 and then
sending $w$ to zero gives~7. The reflected cells ask for the
description in which spectral variables become particle coordinates.
Braden, Marshakov, Mironov and Morozov constructed this duality
explicitly for two particles \cite{DualCMBMMM}. Mironov, Morozov and
Zenkevich also related elliptic Ruijsenaars and XYZ spectral curves
through the dual toric presentations of compactified gauge theories
\cite{IntroMMZSpectral}. Figure~\ref{fig:mirror-diamond} records
which of these exchanges can be followed at the level of marked
opers. In particular the full comparison of the two elliptic
Calogero-Moser markings is still open.

\subsection{Elliptic oper flags, flat lines and spectral divisors}
A polynomial is determined by its leading coefficient and its zeros. On $\mathcal{E}_\tau=\mathbb C/(\mathbb Z+\tau\mathbb Z)$ the analogous object is a nonzero holomorphic section of a line bundle. Its zero divisor has the degree of the bundle. At fixed degree the sum of its zeros in the group law of $\mathcal E_\tau$ determines the isomorphism class of the bundle. On the universal cover a section is represented by a function whose transformation under each period is given by a multiplier, its factor of automorphy. In a difference equation the shifted and unshifted products must have the same factors. In a differential equation differentiating the theta multiplier creates a lower-row term in a Wronskian. Both features survive in the equations for the roots.

In rank two the two flags are simply two line subbundles of a bundle $V$ with trivial determinant. Fix a translation $T$ by a point of infinite order and an isomorphism $A:T^*V\to V$ transporting the fiber over $T(z)$ to the fiber over $z$. The \emph{cyclic oper line} $S$ is a line whose fiber $S_z$, together with $A_z(S_{T(z)})$, spans $V_z$ at a generic point. The \emph{Miura line} $F$ is preserved by transport, $A(T^*F)=F$. Assume $S$ and $F$ are generically distinct. Two divisors now have a direct interpretation. Wedging $S$ with its transported translate gives a map $S\otimes T^*S\to\det V$ whose zeros are the oper sites, with total multiplicity $K=-2\deg S$. The Bethe roots are the zeros of the projection $S\to V/F$, where $S_z=F_z$. Since $V/F\simeq F^{-1}$, their total multiplicity is $d=-\deg S-\deg F$.

Thus $K-2d=2\deg F$. Translation changes the Abel sum of a degree-$n$ line by $n$ times the translation point, up to sign. Since $T^*F\simeq F$ and this point has infinite order, $\deg F=0$. Each Bethe root lowers the $\mathfrak{sl}_2$ weight by two, so the equality $K=2d$ is the zero-weight condition in the rank-two dynamical model. The independent variable $\lambda$ of Felder and Varchenko ranges over $\operatorname{Pic}^0(\mathcal E_\tau)$, the torus of degree-zero lines. Multiplying the highest-weight vector by a product of translated theta sections with prescribed quasiperiodicity cancels the $\lambda$-dependent theta factors in the scalar Bethe equation. The twist survives this cancellation, and the eigenfunction still depends on $\lambda$. The divisor calculation and the comparison with this dressing are given in \cite{KZell,KZrank,FVB}.

Can one recover the oper flag from its Bethe roots? In the split rank-two problem, fix the transport and its ordered invariant summands. In these coordinates let $(Q,P)$ generate the cyclic line. The roots, the line bundle of $Q$ and a normalization specify $Q$. One also prescribes the top Wronskian, including its normalization. The unknown is the second component $P$ for which the wedge of $(Q,P)$ with its transported translate equals that Wronskian. At a simple zero of $Q$, the Bethe equation makes the prescribed polar part of $P/Q$ compatible with its translate. If the degree-zero line carrying $P/Q$ is nontrivial, its $H^1$ vanishes, so the prescribed polar parts lift to a global meromorphic section. Its $H^0$ vanishes as well, giving uniqueness and forcing the remaining holomorphic error in the difference equation to vanish. For the trivial line there is a residue condition on the polar parts and a holomorphic constant to determine.

At higher rank the inputs are the normalized principal minors, including the top Wronskian, and the ordered transport and line-bundle data. Proposition~\ref{prop:mon-dual-inverse} applies the same lifting argument successively to the mixed minors. It reconstructs all components of the cyclic vector when they have common degree, the lower minors have simple admissible roots, and the relative degree-zero lines are nontrivial. Its successive transported spans recover the flag. Differential flags have a corresponding construction by meromorphic primitives with assigned multipliers. At common degree one the site kernels of the full matrix give another difference equation. Its matrix is an ordinary elliptic Ruijsenaars matrix, and its diagonal residues express the electric momenta in terms of adjacent principal determinants. This recursion gives a local symplectic identity at arbitrary rank,
\[
 \sum_{i=1}^N dz_i\wedge d\log Y_i
       =\sum_{a=1}^N dt_a\wedge d\log x_a .
\]
Here $t_a$ are the lifted zeros of the degree-one components, $x_a$ are their twists, $z_i$ are the zeros of the full determinant, and $Y_i$ are the electric momenta. The elliptic modulus and the translation are fixed in this formula. Identifying the particle Hamiltonians exchanged by this change of coordinates requires a comparison of their spectral invariants.

What are the Hamiltonians on the magnetic side of this change of variables? At oval~2 the top minor is the determinant of the translates of $N$ degree-one theta sections. Letting the step tend to zero and replacing the rows by divided differences gives the determinant of their covariant derivatives at oval~4. In the odd theta frame let $D(v)$ denote either determinant. Zotov proved that for fixed spectral arguments $u,v$ one has
\[
 \left\{\frac{D(u)}{D(0)},\frac{D(v)}{D(0)}\right\}=0 ,
\]
and that $N$ such evaluations are generically independent on the $2N$-dimensional particle phase space \cite[Theorems~1--2 and \S7.1]{ZotovKS2026}. Thus prescribing the top section up to scale, including its Abel characteristic, selects a common level of a complete family of Hamiltonians. The proper minors also give a proof of involution. Their adjacent relations express the difference of the canonical one-forms at ranks $k$ and $k-1$ as the contribution of the $k$th particle and a closed form. Summing in $k$ gives coordinates conjugate to the top zeros (Propositions~\ref{prop:oval2-wronskian-integrability} and~\ref{prop:oval4-wronskian-integrability}).

In the algebro-geometric integration of soliton equations, a \emph{Baker-Akhiezer function} is a wavefunction on a marked spectral curve. Away from the marked points its poles are bounded by a fixed divisor. At the marked points one prescribes its asymptotic behavior, typically an exponential in the hierarchy times, and a normalization. In the usual one-point construction, a nonspecial pole divisor of degree equal to the genus and the prescribed leading coefficient determine the wavefunction uniquely for generic values of the times. Its dependence on the spatial and time variables solves the auxiliary linear equations of the hierarchy. Krichever used this construction for elliptic Calogero-Moser, and Krichever and Zabrodin gave its difference analogue for Ruijsenaars systems \cite{IntroKrichever,KricheverZabrodinRS}.

Here the characteristic equation of the particle matrix defines the spectral cover of $\mathcal{E}_\tau$, and a simple eigenvalue gives an eigenline over a regular point of the cover \cite{IntroKrichever,IntroNekrasov}. For Abel inversion we use the spectral quotient of the particle bundle.
At a simple eigenvalue the eigenline projects isomorphically to that
quotient. At ramification the quotient carries the extension data
described in Section~\ref{sec:ba-spectral-line}. We normalize its
section with the hierarchy times fixed. In the Ruijsenaars construction of Section~\ref{sec:ers-geometric-oper}, varying the argument $x$ twists the spectral line by the pullback of a degree-zero line from $\mathcal E_\tau$. On the regular locus a section with an allowed simple pole at the distinguished point is unique once its leading coefficient is fixed. Evaluating this family at ordered points of the spectral cover gives a vector of functions of $x$. Its transported translates give the rows of the difference oper. In the Calogero-Moser construction one uses its successive differential jets.

Holding particle positions fixed and prescribing all classical Hamiltonians gives a finite problem. At the ordinary elliptic Ruijsenaars and Calogero-Moser ovals its generic solutions are the joint eigenvalue tuples of commuting operators on the $N!$ assignments of $N$ distinct colors to $N$ sites. We call the system of transports built from Felder's elliptic face matrix the \emph{Felder permutation model}. Its small-step limit is the \emph{Kronecker permutation model}, in which the elliptic Kronecker function gives the amplitude for exchanging two colors \cite{Ch,ArchiveECM}. Each eigenline selects a particle solution. Its quotient line determines an unordered divisor on the nonspecial
chart. On the regular locus of Section~\ref{sec:ba-regular-marking},
ordering that divisor gives a marked oper and its Wronskians at oval~3 or~6.

For XXX and XXZ the algebraic Bethe ansatz also constructs a joint eigenvector from the roots for fixed sites, representation and twist. An analogous representation-theoretic construction for the elliptic permutation models is a question for future work (Sections~\ref{sec:oval3} and~\ref{sec:oval6}). In the oper correspondence the shift factors and differential exponents of the Wronskians are read from the marked spectral points.

\subsection{The double-elliptic surface and its two limits}
At the double-elliptic oval, the position and momentum directions each have an elliptic parameter. Earlier algebraic descriptions of double-elliptic dynamics and the quantum Hamiltonian current point to a determinant with two spectral parameters \cite{IntroBGOR,KS,GZ}. The construction here uses an Abelian surface with a cyclic translation. An orbit of a single section supplies the rows, and their determinant descends as a theta section of polarization type $(1,N)$. Keeping $N-1$ marked columns has a geometric consequence visible only on the surface. On the finite rank-drop chart their maximal minors cut out a subscheme of length $N-1$. With the flat characteristic of the remaining column fixed and the relative characters nonresonant, the top section extends to a full marked matrix precisely when it vanishes on this subscheme. The condition keeps multiplicity information when points meet. The characteristic determinant gives the classical double-elliptic current and specializes to an ordinary Ruijsenaars pencil at one boundary. We call this geometric Bethe model the \emph{cyclic theta model}. Its surface $QQ$-system comes from adjacent minors on the cyclic orbit. Its Bethe equations impose compatibility on their zero divisors and incidence of the top section with the marked scheme. A microscopic spin chain producing these equations remains to be identified.

The divisor of the top Wronskian at the apex is a curve on the spectral surface.
Zotov's translated theta matrix identifies this curve with the locus of
flat twists for which a theta section vanishes at all $N$ particle points
\cite[\S7.2]{ZotovKS2026}. For centered particles this is the support map
in Gulbrandsen's rational Lagrangian fibration. On its regular locus
the $N-1$ relative KS Hamiltonians are affine coordinates of the curve
in its linear system (Section~\ref{sec:dell-support-fibration}).
This description uses the classical particle form at fixed elliptic
parameters and coupling \cite[Theorem~1.3]{GulbrandsenKummer}.
There is a second description in the original particle variables.
Dropping one column, the common zeros of the remaining maximal minors
give $N-1$ points $(z_i,\lambda_i)$ on the spectral surface. On the
regular finite chart the particle form is
$\sum_i dz_i\wedge d\log(\lambda_i^{-1})$. The curve equation at
these points is a linear system for the relative Hamiltonians
(Section~\ref{sec:dell-minor-separation}).

Why does omitting a column have a geometric meaning? Penciak's
description of spin Ruijsenaars-Schneider particles uses a sheaf
with two framings on a ruled surface \cite{Pen}. In his Berkeley
workshop talk he asked for a parabolic Hitchin description of the
double-elliptic spectral sheaves \cite{Talk}. Here the full Wronskian
is a map to the direct image of a theta line. Its determinant cuts
out the moving curve. Along that curve the kernel singles out the
direction in which a section may have a simple pole. Allowing this
pole recovers the target bundle, hence the orbit rows after a
starting sheet has been chosen. Projecting the kernel to one flat
quotient gives exactly the ideal of the retained minors
(Theorems~\ref{par:recon} and~\ref{par:minor}).

This construction works directly on the polarized surface.
For example, a surface of Picard rank one has no elliptic
quotient, since a fiber would give a nonzero divisor class of
square zero. The ruled surfaces enter when one elliptic parameter
vanishes. In one direction the normalized spectral curve covers
the elliptic base with degree $N$ and has one pair of points to
identify. In the other it is a graph with $N$ such pairs.
The line on the graph alone would lose all the relative momenta.
Sections~\ref{par:glueform} and~\ref{sec:ers-prym} compute the two
reductions. On the smooth surface the Poisson pairing comes from
the sheaf. The ordinary Hitchin form on an auxiliary curve pulls
back to zero on the split family (Section~\ref{par:auxcurve}).

%% file: sections/diamond.tex
\subsection{Phase spaces and the six diamond diagrams}
\label{sec:framework}\label{amsframe:section}
Consider $N$ particles with distinct positions and an ordering of their labels.
Locally on phase space choose additive coordinates $u_a,v_a$ and the
holomorphic symplectic form $\sum_a du_a\wedge dv_a$. A Hamiltonian can
depend rationally on $u_a$, rationally on an exponential of $u_a$, or
elliptically on $u_a$. The same three possibilities occur for $v_a$.
We denote these types of dependence by $A,T,\mathcal{E}$. For example, in the ordinary
elliptic Ruijsenaars-Schneider model the interaction is elliptic in position
differences, while the momenta enter through $Y_a=e^{v_a}$. Its local
two-form is $\sum_a du_a\wedge d\log Y_a$. In the rational
Calogero-Moser model both types are additive. This convention classifies
the functions on an open phase space. The period lifts, central reduction,
and behavior along the collision divisors enter into the construction of
the phase space itself.

\begin{table}[htbp]
\caption{From a marked oper to a particle level in the magnetic frame.
The oval numbers link to the hypotheses on the flags, divisors and particle positions.}
\label{tab:oval-dictionary}
\centering\small
\setlength{\tabcolsep}{4pt}
\renewcommand{\arraystretch}{1.12}
\newcolumntype{J}{>{\raggedright\arraybackslash}X}
\begin{tabularx}{\textwidth}{@{}r J J J@{}}\toprule
Oval & Oper and its flag & Bethe or spectral data & Classical particle level \\ \midrule
\ref{sec:oval1} & The initial row on the Abelian cover and its translates give a flag of kernels on the graph modification.
& The proper minors satisfy surface $QQ$. With $N-1$ columns marked, completion tests vanishing on their rank-drop scheme.
& The normalized coefficients of the top determinant fix the centered DELL level. \\ \addlinespace
\ref{sec:oval2} & Translates of a cyclic line in a split elliptic difference bundle.
& The theta $QQ$ equations recover the components at nonresonance. An XYZ comparison also uses the boundary multipliers.
& In degree one the top section fixes the dual eRS level. Its kernels at its zeros give an electric eRS matrix. \\ \addlinespace
\ref{sec:oval3} & Order the evaluation divisor on the spectral cover and translate the Baker-Akhiezer sections.
& The proper minors satisfy shift $QQ$. The inverse Felder transports act on the $N!$ color assignments.
& At fixed positions their joint eigenvalues give the multiplicative momenta on the ordinary eRS level. \\ \addlinespace
\ref{sec:oval4} & Jets of theta sections with fixed Floquet characters give the differential flag.
& The differential $qq$ equations impose the dynamical elliptic Gaudin root conditions.
& In degree one the top Wronskian fixes the magnetic dual eCM level. The one-puncture connection records the period data. \\ \addlinespace
\ref{sec:oval5} & Multiplicative translates of affine cyclic components with diagonal twist.
& The roots of the principal minors are the nested XXZ roots for fundamental sites.
& At the twist positions, constant terms recover the momenta. The tRS characteristic roots are the sites. \\ \addlinespace
\ref{sec:oval6} & Jets at an ordered Baker-Akhiezer divisor. A second construction uses a one-point oper with Bloch data.
& The jets give differential $qq$. The Kronecker operators act on color assignments. In rank two the one-point problem gives Hermite-Bethe roots.
& The color spectrum gives the momenta on the fixed-position eCM fiber. In rank two the Lam\'e accessory parameter gives the relative energy. \\ \addlinespace
\ref{sec:oval7} & Logarithmic jets on $\mathbb C^\times$ with exponents at zero.
& The residues at apparent poles give the trigonometric Gaudin equations.
& Interpolation at the shifted exponents gives the rRS matrix with the prescribed site polynomial. \\ \addlinespace
\ref{sec:oval8} & Additive translates on $\mathbb C$ with multiplicative twist eigenvalues.
& At a root and its backward translate the adjacent minors give the XXX equations.
& Differentiation at the twist nodes gives the tCM matrix. Its characteristic polynomial is the top Wronskian. \\ \addlinespace
\ref{sec:oval9} & Ordinary jets on $\mathbb C$ after removing the twist exponentials.
& Cancellation of residues at the apparent poles gives the rational Gaudin equations.
& Differentiation at the additive twist nodes gives the rCM matrix and its rank-one commutator relation. \\
\bottomrule\end{tabularx}
\end{table}

\par\smallskip\noindent\textbf{The oper correspondence in arbitrary rank.}
For each oval, the proper Wronskians of the two flags give the geometric
Bethe equations. The classical level in Table~\ref{tab:oval-dictionary}
has a different description according to the base of the oper. At
ovals~5, 7, 8 and~9 the canonical polynomial opers, their Bethe data
and the particle level give presentations of the same localized
coordinate algebra \cite[Theorems 2.12, 3.24, 2.17 and 3.20]{Zoo}.
At ovals~2 and~4 the normalized principal theta sections reconstruct
the ordered cyclic components on the split, nonresonant chart with
simple separated roots. For degree-one components their top Wronskian
fixes the magnetic level of dual elliptic Ruijsenaars or dual elliptic
Calogero-Moser, respectively
(Propositions~\ref{prop:mon-dual-inverse} and~\ref{prop:mon-diff-completion},
\eqref{eq:diamond-abel-ell} and Proposition~\ref{prop:oval-four-magnetic-determinant}).
Zotov's Theorems~\ref{thm:zotov-oval2} and~\ref{thm:zotov-oval4}
give the dimension of these levels. On the full particle space
the $N$ normalized modes Poisson commute and have generic differential
rank $N$ \cite[\S7.1]{ZotovKS2026}. Each regular common level is
therefore Lagrangian. One of the $N$ integrals fixes the Abel
characteristic.

At ovals~3 and~6, fix the source particle configuration and the target
positions. On the smooth split spectral chart, a target point of the
isospectral fiber gives the quotient spectral line of
Section~\ref{sec:ba-spectral-line}. Abel inversion recovers its
unordered evaluation divisor on the nonspecial locus. On the admissible chart of
Section~\ref{sec:ba-regular-marking}, ordering the divisor gives the
horizontal flag, and translates or jets of the source
Baker-Akhiezer section give the oper flag. The top Wronskian recovers
the target divisor. Multiplication by the spectral eigenvalue on the
direct image of the target line recovers the particle matrix. The
local equations for the zeros of the proper Wronskians give necessary
conditions. The marked points must lie on the specified cover, the
theta characteristics must agree, and the successive row spans must
give the prescribed flag. At oval~6 the source momenta also fix the
first two Laurent coefficients of each wave relative to one another
(Sections~\ref{sec:oval3} and~\ref{sec:oval6}).
At oval~1 the regular centered particle level is a Lagrangian fiber
of the top Wronskian under the hypotheses of
Corollary~\ref{cor:dell-centered-integrability}. With the initial row marked,
$N-1$ columns fixed and the missing flat characteristic prescribed,
the top section completes the columns precisely when it vanishes on
their rank-drop scheme of length $N-1$ on the finite, nonresonant
chart (Proposition~\ref{prop:surface-finite-completion}). At distinct
points of this scheme the surface coordinates give separated
canonical pairs by \eqref{eq:dell-separated-canonical}.

Number the ovals by the convention of \cite{Diamond}. Reading
Figure~\ref{amsframe:diamond} from its top, a step to the left decreases
the type of the position dependence, $\mathcal{E}_x\to T_x\to A_x$. A step to
the right decreases the momentum dependence, $\mathcal{E}_p\to T_p\to A_p$. The
letter preceding RS or CM records the position dependence in the ordinary
particle presentation. Thus tRS at the center is trigonometric
Ruijsenaars-Schneider, and eCM on the right is elliptic Calogero-Moser.
The left elliptic ovals are named by reflection from their ordinary
partners. The central column has equal types in the two coordinates.

The plate on page~\pageref{plate:diamond} writes the one-particle coordinate
curves in blue, in the order momentum times position used in~\cite{Diamond}.
For example, rRS has $\mathbb C^\times\times\mathbb C$ and its reflection
tCM has $\mathbb C\times\mathbb C^\times$. At the central oval, fixing a tRS
characteristic polynomial gives a classical level. At the same oval the
roots of the proper Wronskians specify a state of an XXZ chain. Quantizing
the particle coordinates leads to a third object, the double affine Hecke
algebra (DAHA), whose spherical part contains the Macdonald difference
operators. As the particle number varies, the stable spherical algebra
has an elliptic Hall algebra realization \cite{AtlasSV}. The two algebra
entries in each oval refer to the finite and large particle-rank pictures.
At the apex the two entries give the spherical algebra at fixed
rank and the elliptic Hall algebra acting in all ranks. We complete
both in the two elliptic parameters
(Theorems~\ref{thm:dell-spherical-current} and~\ref{thm:dell-hall-current}).
Where a chain is specified, the spin entry refers to its sites, weights
and boundary conditions. At the double-elliptic apex it refers to the
geometric Bethe equations of the cyclic theta model.

One can follow a single edge in all these descriptions. Along $5\to8$ the
multiplicative shift becomes additive. The XXZ Bethe equations become
XXX equations and the tRS characteristic pencil becomes a trigonometric
Calogero-Moser pencil. At large rank the corresponding algebras are the
quantum toroidal algebra $\DiamondToroidal$ at~5 and its additive
counterpart, the affine Yangian $\DiamondYangian$, at~8~\cite{IntroReview,AtlasTsy}.
At~7 we write \emph{dual} $\DiamondYangian$ for the rational difference
realization. Section~\ref{sec:oval7-yangian} identifies its commuting
operators with the rational Ruijsenaars Hamiltonians. At~4 and~6
the symbols $\mathbf{SH}[[p]]$ and $\mathbf{SH}^{\mathrm{op}}[[p]]$
refer to the two formal actions of the stable spherical algebra on
the cover (Corollary~\ref{rep:46-stable}). The rank element specializes
to the particle number. The parameter $p$ on the plate is denoted by
$\omega$ in the comparison of these two actions. The fixed-rank
sheaves on the elliptic symmetric power are described in
Section~\ref{rep:46-global}.

Table~\ref{tab:oval-dictionary} gives the oper and its two spectral
interpretations at each oval. The six figures that follow use the
same numbering. One can follow a single system through all six,
or follow a degeneration within any one of them.

Figure~\ref{amsframe:diamond} gives the classical Hamiltonians and
their limits (Section~\ref{sec:two-body-edge-limits}).
Figure~\ref{amsframe:spin} follows the Bethe equations
(Section~\ref{sec:spin-edge-parameters}).
Figure~\ref{fig:oper-diamond} shows how the oper flag yields both
sets of equations (Section~\ref{sec:flag-oper-conventions}).
Quantizing the particle coordinates leads to the eigenfunctions
of Figure~\ref{fig:eigenfunction-diamond}
(Section~\ref{sec:quantum-dictionary}).
Figure~\ref{fig:daha-diamond} displays the spherical currents and
mixed relations for the particle actions (Section~\ref{rep:guide}).
Figure~\ref{fig:mirror-diamond} relates systems on the same row by
mirror symmetry and bispectral duality (Section~\ref{sec:mirror-guide}).

\input{figures/oval-diagram}
\begin{figure}[!p]
\phantomsection\label{plate:diamond}
\input{figures/portrait-atlas}
\end{figure}
\input{figures/particle-hamiltonians}
\input{figures/spin-diamond}
\input{figures/oper-diamond}
\input{figures/eigenfunction-diamond}
\input{figures/daha-diamond}
\input{figures/mirror-diamond}

\subsection{Degenerations of the position and momentum curves}
Write $\mathcal{E}_\tau=\mathbb C/(\mathbb Z+\tau\mathbb Z)$ with
$\operatorname{Im}\tau>0$, $p=e^{2\pi i\tau}$, and $X=e^{2\pi i u}$.
The same curve in multiplicative coordinates is $\mathbb C^*/p^{\mathbb Z}$.
In the Hamiltonian and Bethe diagrams
(Figures~\ref{amsframe:diamond} and~\ref{amsframe:spin}) the letter $p$ stands for
$e^{\pi i\tau}$, whose square is the parameter used here and in the
quantum particle operators.
In the portrait diagram the subscripts on $\mathcal{E}_x$ and
$\mathcal{E}_p$ specify the position and momentum factors, respectively.
The multiplicative theta function and its nodal limit can be normalized by
\[
 \theta_p(X)=(1-X)\prod_{m\ge1}(1-p^mX)(1-p^m/X),
 \qquad \theta_0(X)=1-X.
\]
An odd additive theta function $\vartheta(u)$ has leading term proportional
to $\sin\pi u$. The normalization-independent Kronecker section
\[
 \Phi(v,u)=\frac{\vartheta'(0)\vartheta(v+u)}
                   {\vartheta(v)\vartheta(u)}
 \quad\longrightarrow\quad \pi(\cot\pi v+\cot\pi u)
\]
retains the spectral parameter after the degeneration. Both limits are
locally uniform on compact sets of finite lifts away from the poles. To
follow a point approaching the node one needs a second local coordinate.

\phantomsection\label{atlas:position-limits}%
There are four elementary operations in the diagram. Degenerating the
\emph{elliptic parameter of the positions} with the momentum parameter fixed gives the edges
$1\to2$, $3\to5$, and $6\to8$. In the last two cases the substitution
above acts directly on the kernel of the particle Lax matrix.
\phantomsection\label{atlas:momentum-limits}%
Degenerating the \emph{elliptic parameter of the momenta} gives $1\to3$, $2\to5$, and
$4\to7$. At the apex the discrete Fourier mode $n\in\mathbb Z$ of one
particle has the weight $\omega^{n(n-1)/2}$. Exactly $n=0,1$ survive
at $\omega=0$. The product over $N$ particles consequently becomes a
sum over subsets of $\{1,\ldots,N\}$, which is the source of the
ordinary Ruijsenaars Hamiltonians at that edge \cite{KS,GZ}.

The operation $T_x\to A_x$ occurs on $2\to4$, $5\to7$, and $8\to9$.
In the cyclic flag it is a confluence of transports. Suppose a shift
$T_\delta$ has infinitesimal generator $D$, and the twist of color $a$
is $e^{\delta c_a}$. Then the $j$th divided difference has limit
\[
 \delta^{-j}(e^{\delta c_a}T_\delta-1)^j s_a
       \longrightarrow (D+c_a)^j s_a .
\]
For the multiplicative shift $z\mapsto e^\delta z$ one obtains
$D=z\partial_z$. An additive translation gives $D=\partial_z$. The
change from powers of transport to powers of transport minus the identity
is triangular with diagonal entries one. Performing it before taking a
determinant explains the precise power of $\delta$ that divides each minor.

The operation $T_p\to A_p$ occurs on $3\to6$, $5\to8$, and $7\to9$.
Here one expands the multiplicative particle momenta at the identity.
For instance $z=1+\epsilon u$ and $q=1+\epsilon h$ give
$\epsilon^{-1}(qz-1)=u+h+O(\epsilon)$. Thus a multiplicative shift
induces a finite additive shift in the new variable at $5\to8$.
At the ordinary elliptic edge the expansion also changes the spectral
frame. If $L_R(u,\epsilon)=I+\epsilon M(u)+O(\epsilon^2)$,
the polynomial to retain is
\[
 \epsilon^{-N}\det\big((1+\epsilon w)I-L_R(u,\epsilon)\big)
     \longrightarrow\det(wI-M(u)).
\]
The scalar part of $M$ shifts $w$. The matrix calculation in the elliptic
section determines that shift as well as the momentum normalization.

Two successive operations can be made in either order on four faces,
with intermediate ovals $\{2,3\}$, $\{4,5\}$, $\{5,6\}$ and $\{7,8\}$,
respectively. One way to compare the orders is to exhibit a single
holomorphic two-parameter family after choices of local frames. Restriction
to the two coordinate axes then determines a common value at the origin.
For a flag this argument requires a nonvanishing minor of each proper
rank in the limiting frame. For a quantum eigenline it requires an
extension of its projector, for example by a resolvent contour which
separates a simple eigenvalue throughout a neighborhood. Such conditions
specify the geometric object which actually reaches the corner.

\input{sections/particle-limits}
\input{sections/spin-limits}

\subsection{Oper flags, Wronskians and classical levels}
\label{sec:flag-oper-conventions}
Figures~\ref{amsframe:diamond} and~\ref{amsframe:spin} describe two
uses of a single matrix. Its proper minors give the Bethe roots.
Its determinant, together with the spectral line when needed,
determines the particle data. Figure~\ref{fig:oper-diamond} describes
how to form its rows from a cyclic section at each oval.

Let $C$ be a smooth curve and $V$ a vector bundle of rank $N$ with a
complete flag of subbundles $0=V_0\subset V_1\subset\cdots\subset V_N=V$,
where $\operatorname{rk}V_i=i$. Write $G_i=V_i/V_{i-1}$. We first give
the definitions on the open set where transport is regular. In type
$\mathrm{SL}(N)$ we also fix a trivialization of $\det V$ preserved by
transport. Keeping the determinant line gives the $\mathrm{GL}(N)$ convention.

A \emph{differential oper} carries a connection $\nabla$ satisfying
$\nabla V_i\subset V_{i+1}\otimes K_C$. Its component transverse to
$V_i$ induces an isomorphism of lines
$\beta_i:G_i\longrightarrow G_{i+1}\otimes K_C$ for $1\le i<N$.
This component is linear over functions because the term $df\otimes s$
in $\nabla(fs)$ projects to zero for $s\in V_i$. For a
\emph{difference oper}, let $T:C\to C$ be an automorphism and fix
inverse transport $A:T^*V\dashrightarrow V$, invertible meromorphically.
At a point $z$ it sends $V_{Tz}$ to $V_z$. The oper conditions are
$A(T^*V_i)\subset V_{i+1}$ and the isomorphisms
$\beta_i:T^*G_i\longrightarrow G_{i+1}$. In both cases the flag
and transport are taken up to a bundle isomorphism intertwining the data
\cite{IntroBD,IntroKSZ,IntroFKSZ,Zoo}.

The cyclic line is $V_1$. Take a local generator $s$ and write
$\mathcal D=\nabla_D$ for a nonvanishing local vector field $D$, or
$\mathcal D s=A(T^*s)$ in the difference case. On the common domain of
the iterates the oper conditions give
\[
 V_i=\langle s,\mathcal Ds,\ldots,\mathcal D^{i-1}s\rangle .
\]
Indeed $\beta_i$ supplies the next direction modulo $V_i$.
Conversely, if these spans have the indicated ranks, they define an
oper there. Replacing a generator by a unit times $s$ gives an
invertible triangular change of the derivative rows, or rescales each
translated row by the corresponding translated unit.

To prescribe \emph{oper singularities}, fix the extension of the
bundle and flag at the marked points. At an ordinary point of transport
use holomorphic frames for the graded lines. A site of multiplicity
$m_i$ in color $i$ means that $\beta_i$ is a unit times the $m_i$th
power of a local parameter. The site factors $\Lambda_i$ record these
effective divisors in the chosen color order. On a smooth curve the
saturation of a generically cyclic span extends its subbundle across a
point. In Pl\"ucker coordinates this amounts to dividing by their common
local factor. This factor records the loss of rank of the original
rows. At a pole of a differential connection we specify its polar type
separately. A regular singular connection admits a logarithmic lattice,
in which $\nabla$ takes values in $V\otimes K_C(D_{\rm pole})$ for a
reduced pole divisor $D_{\rm pole}$. In a difference problem one fixes
the poles and zeros of the transport and the frames on the required
translates before reading the graded divisors. The finite base scheme
at oval~1 requires the surface construction of Section~\ref{sec:oval1}.

A \emph{Miura oper} adds a second complete flag $F_\bullet$. It is
horizontal, meaning $\nabla F_j\subset F_j\otimes K_C$, or
$A(T^*F_j)=F_j$ on the regular locus. A \emph{twist} fixes the
meromorphic gauge class of the transport. For example, inverse
transport is $Z$-twisted when a meromorphic change of frame $g$
gives $A(z)=g(z)Zg(Tz)^{-1}$, with $Z$ a fixed diagonal matrix in
the split frame. On the polynomial charts the gauge is meromorphic
on $\mathbb P^1$, so its matrix entries are rational functions.
On an elliptic curve a gauge must respect the transition functions
of the chosen bundles. The differential models use $d+Z\,dz$ or
$d+Z\,dz/z$ in the rational and logarithmic coordinates, respectively.
For the initial minors below, order the
summands so that $F_{N-i}$ consists of the last $N-i$ directions.
Taking the determinant of $V_i\longrightarrow V/F_{N-i}$ gives
the relative Wronskian of the two flags. Away from prescribed sites
it vanishes exactly where $V_i$ meets $F_{N-i}$.
With inverse
parallel transport $\operatorname{diag}(x_1,\ldots,x_N)$, define the
raw initial minors, for an ordered set $I$, by
\[
 D_I(z)=\det\big[x_a^j s_a(T^jz)\big]_{0\le j<|I|,\ a\in I},
 \qquad D_i=D_{\{1,\ldots,i\}},\quad D_0=1.
\]
For example, in rank two the top wedge is $s\wedge\mathcal Ds$.
At a zero of the first projected component of $s$, the cyclic line
meets the complementary Miura line. The top wedge can remain nonzero
there. This is how a Bethe root can move while the oper singularities
stay fixed.

One identity explains the passage from an oper to a Bethe equation.
Write $E_i$ for the minor obtained from $D_i$ by replacing color $i$
with $i+1$. Condensation of the $(i+1)$-row block gives
\begin{equation}
 x_{i+1}D_i\, T E_i-x_i(TD_i)E_i=D_{i+1}\,T D_{i-1},
 \qquad (Tf)(z)=f(Tz).
 \label{amsframe:rawqq}
\end{equation}
Indeed the determinant formed by dropping the first row of a block is
the translated determinant multiplied by the product of the twists of
its columns. In the condensation identity all twists common to the two
column sets cancel. For a simple zero $u$ of $D_i$, evaluation at $u$
and $T^{-1}u$ eliminates the same unknown $E_i(u)$. On the separated
locus one obtains
\begin{equation}
 \frac{D_{i+1}(u)D_{i-1}(Tu)}
      {D_{i+1}(T^{-1}u)D_{i-1}(u)}
 =-\frac{x_i}{x_{i+1}}
       \frac{D_i(Tu)}{D_i(T^{-1}u)} .
 \label{amsframe:root}
\end{equation}
Factoring out the common singularity divisors in
\eqref{amsframe:rawqq} inserts the site functions into
\eqref{amsframe:root}. The differential version follows by confluence.
There the equation at a moving root kills the residue of a meromorphic
one-form, and a local primitive reconstructs a neighboring Wronskian.
Global reconstruction also imposes the prescribed period multipliers
or the polynomial boundary condition of the oval. This
provides a common geometric origin for the polynomial, trigonometric and
theta-function root interactions in the sections that follow \cite{Zoo,KZell}.

Degrees already contain information about the quantum space. On the
elliptic curve suppose the two normalized minors $Q_i^\pm$ have the
same degree $n_i$, with $n_0=n_N=0$, and the remaining source
$\Lambda_i$ has degree $k_i$. Translation preserves degree, so the
two sides of the normalized adjacent identity give
\[
 k_i=2n_i-n_{i-1}-n_{i+1},\qquad
 \sum_{i=1}^{N-1} k_i\varpi_i=\sum_{i=1}^{N-1}n_i\alpha_i .
\]
Here $\alpha_i$ and $\varpi_i$ are the simple roots and fundamental
weights of $A_{N-1}$. The second equality follows by pairing with each
simple coroot. For $N=2$ it says that total site weight $K$ requires
$K/2$ lowering operations. For a general line section on an elliptic
curve one also fixes the Abel sum of its zeros. Thus the root count
and the period characteristic are distinct geometric data. Their
respective roles in the zero-weight condition and the dynamical Bethe
equation are computed in Section~\ref{sec:oval2} \cite{FVB,KZrank}.

\subsubsection{Classical fibers and quantum/classical duality}
On the canonical polynomial charts every component of the cyclic
generator is affine in the spectral coordinate. After a scalar
normalization the top matrix takes the form $zB-C$, with $B$ invertible.
Prescribing its normalized determinant amounts to the full set of
classical level equations
\begin{equation}
 \frac{\det(zB-C)}{\det B}
    =\det(zI-CB^{-1})=\prod_{j=1}^N(z-a_j).
 \label{amsframe:pencil}
\end{equation}
Thus the same singularity data which supply the site factors on the
Bethe side prescribe all characteristic coefficients on the particle
side. Given positions, a solution assigns momenta. Varying the
positions lets these solutions move on an isospectral leaf. On an
elliptic curve the top wedge is a theta section and its characteristic
has to agree with the prescribed section before the coefficients can
be compared. On an ordinary elliptic spectral cover one also needs the extended
quotient line to reconstruct the particle matrix. Multiplication by
the spectral eigenvalue on the direct image of that line gives the
endomorphism in the particle bundle. At the apex a determinant current
with two spectral parameters replaces the polynomial pencil \cite{GZ}.

In the sense of \cite{Zoo}, \emph{quantum/classical duality via opers}
relates the geometric Bethe data of a flagged oper to the classical
fiber at fixed external parameters. The marking and the scope of the
converse at each oval are specified after Table~\ref{tab:oval-dictionary}.
A further representation-theoretic question is to realize these data
in a lattice model with a prescribed representation, weight sector and
boundary character, and to construct its eigenvectors from the roots.
Sections~\ref{sec:ers-marked-eigenlines} and~\ref{sec:ecm-marked-eigenlines}
formulate this question for the Felder and Kronecker permutation models,
respectively. On a generic
reduced fiber, one may describe the correspondence on points, or on
joint eigenlines when the joint spectrum is simple. At a multiple
solution, the local algebra of functions records the multiplicity. A
comparison over that locus requires maps of the local algebras, or an
equivalent family of schemes. In particular, the ordering of the
horizontal flag, the ordering of an evaluation divisor, and the number
of momentum solutions of \eqref{amsframe:pencil} are separate choices
or counts.

\subsubsection{Following a flag along an edge}
\label{sec:geometric-edges}
Start at the apex of Figure~\ref{fig:oper-diamond}. In the chart
$z=\tau/2+z_0$, pinching the position torus ($e^{2\pi i\tau}\to0$)
leaves, after the row normalization of
Proposition~\ref{prop:apexnew-rows}, the entries
$\xi_a^j\theta_\omega(P_a t^j v)$. These are translates of one theta
section on the surviving momentum curve. Pinching the momentum torus
instead ($\omega\to0$) retains just the modes $n=0,1$. The surface
matrix becomes a pencil. Its cokernel on the spectral curve gives a
quotient line. On the nonspecial chart, Abel inversion of that line gives the
evaluation points of the flag at~3 (Section~\ref{sec:apexnew-edges}).
Thus the two outgoing arrows retain different data from the same matrix.

On the face $2,4,5,7$ the two operations act on different parts of a
row. A node on the elliptic curve replaces a degree-one theta section
by an affine polynomial on its multiplicative normalization.
A small step $h$ with twist $e^{h c_a}$ replaces translates by
divided differences tending to $(\partial_u+c_a)^j s_a$. In the nodal
coordinate $Z=e^{2\pi i u}$, this derivative becomes
$2\pi i Z\partial_Z+c_a$. This accounts for the logarithmic jets
at~7 and the rescaling of their exponents. Section~\ref{sec:oval4}
performs both operations on the minors in a common theta frame.

On the smooth marked chart of $3\to6$ reflect both the spectral
coordinate and the Baker-Akhiezer argument. Reflect the ordered site
lifts as in Section~\ref{sec:limit-3-5}. The eRS translation
$x_R\mapsto x_R-\eta$ then acts as $x_C\mapsto x_C+\eta$, with
multiplier $\lambda_{R,a}=1+\eta\gamma_a+O(\eta^2)$, where
$\gamma_a=\lambda_{C,a}/\nu+\zeta_A(u_a^C)$. Its forward
difference limits to $\partial_{x_C}+\gamma_a$.
The adjacent root equation uses the difference of the two exponents.
The starred nodal edges out of~3
and~6 require more care. At a node the two fibers on the normalization
are identified by a gluing scalar. This scalar survives the limit and
enters the Baker-Akhiezer interpolation, as seen in
\eqref{eq:apexnew-abelnodal}. At~5 or~8 one can recover an affine cyclic
generator on the regular polynomial chart from the limiting particle
data. Identifying all its proper minors with the original marked
Baker-Akhiezer minors additionally requires matching their characters
and evaluation divisors (Sections~\ref{sec:oval1} and~\ref{sec:oval6}).

Finally the lower square has an affine chart in which the four flag
limits can be checked before taking any determinant. With
$z=1+au$, $q=1+abh$ and $\xi_i=1+bc_i$, transport on an affine row
has normalized difference $(\xi_i T-1)/b=
c_i+h(1+bc_i)(1+au)\partial_u$. Setting $a=0$ makes the step in $u$
additive; setting $b=0$ first gives the logarithmic jet in $z$.
Both routes end at $c_i+h\partial_u$. Formula~\eqref{eq:lower-whole-square}
gives the same limiting minor for every choice of rows.

\subsection{The quantum spectrum and particle eigenfunctions}
\label{sec:quantum-dictionary}
We now quantize the particle momenta. The positions become the
arguments of a joint eigenfunction, and the Hamiltonians act by
differential or difference operators. Figure~\ref{fig:eigenfunction-diamond}
follows these functions under degeneration. At ovals~5 and~8 the
vertex series truncate at partition weights to Macdonald and Jack
polynomials, respectively. The geometry explains why a generating
series of curve counts should satisfy the particle equations.

For a Nakajima quiver variety $X$, the K\"ahler variables $z_i$ record
the degrees of curves. Choose line bundles $L_i$ with divisor classes
$D_i=c_1(L_i)$, and write $d_i=\int_d D_i$ for the degree of a curve
class $d$ in the $i$th direction. Its contribution to a generating
series has weight $z^d=\prod_i z_i^{d_i}$. In equivariant quantum
cohomology a divisor insertion measures this degree. The corresponding
quantum differential equation for a flat section $\Phi$ is
\[
  \kappa z_i\frac{\partial\Phi}{\partial z_i}
       =(D_i\star_z)\Phi .
\]
Here $D_i\star_z$ denotes quantum multiplication by $D_i$ and
$\kappa$ is the connection parameter. The Yangian action on
equivariant cohomology gives a formula for these divisor operators
\cite{IntroMO}.

In equivariant $K$-theory the source curve $\mathbb P^1$ carries a
rotation of character $q_{\rm s}$. On a line of degree $d_i$ the
characters of its fibers at $0$ and $\infty$ differ by $q_{\rm s}^{d_i}$
in the chosen orientation. Multiplying a degree-$d$ term by this
character replaces $z_i$ by $q_{\rm s}z_i$. Gluing quasimaps at a
marked point realizes this shift as transport on $K_T(X)$. More
precisely, let $\Psi(z)$ be the capping operator, the two-point
quasimap series with a relative condition at $0$ and a nonsingularity
condition at $\infty$. For a tautological determinant line $L_i$ one has
\[
  \Psi(z_1,\ldots,q_{\rm s}z_i,\ldots)\,L_i
       =M_{L_i}(z)\,\Psi(z).
\]
On the left $L_i$ acts by tensor product. On the right $M_{L_i}(z)$ is
the operator obtained from two relative marked points with the
determinant insertion \cite[Theorem~2.12]{IntroKPSZ}. This is the
quantum $K$-theory difference equation for the capping operator.
For cotangent bundles of Grassmannians, Pushkar, Smirnov, and Zeitlin
identified the XXZ Baxter $Q$-operator with quantum multiplication by
the generating series of quantum exterior powers of the tautological
bundle \cite{IntroPSZ}. For the cotangent bundle of the full flag variety, the normalized vertex
functions are joint eigenfunctions of the trigonometric Ruijsenaars
operators at oval~5 \cite{IntroKPSZ,IntroQKZ}.

A second construction uses the finite Laumon spaces for the full flag
variety. A point of the based Laumon space of
multidegree $\mathbf d$ is a chain of locally free subsheaves on
$\mathbb P^1$,
\[
  0\subset\mathcal F_1\subset\cdots\subset\mathcal F_{N-1}
     \subset\mathcal O_{\mathbb P^1}^{\oplus N},\qquad
  \operatorname{rk}\mathcal F_i=i,\qquad \deg\mathcal F_i=-d_i .
\]
Near $\infty$ these are subbundles and their fibers at $\infty$ form
the prescribed standard flag. Away from $\infty$ the quotients may
have torsion. Such a point is called a \emph{based quasiflag}. Where
the quotients are locally free it defines a map to the full flag
variety, and the torsion records its defects. The degree series of
equivariant integrals of the tangent Chern polynomial, with the prefactor
of \cite[Theorem~7.5]{QLowNegut}, gives a Calogero-Sutherland
eigenfunction at oval~8.

Along $1\to3\to6$ the affine Laumon spaces $\mathcal L_{\mathbf d}$
of framed parabolic sheaves supply all three series. At oval~1 each
coefficient is an equivariant elliptic genus, the localized Euler
characteristic of the elliptic class on $\mathcal L_{\mathbf d}$.
Division by the bulk partition function and degree-zero normalization
precede the stationary limit. Proposition~\ref{prop:dell-equal-shift-laumon}
identifies the limit as a DELL eigenfunction for $t=Q=q_{\rm s}$ and
generic framing in every rank. At $t=1$ only the empty fixed point contributes.
At generic framing and coupling, Theorem~\ref{thm:dell-all-rank-laumon}
proves that the normalized full-flag genus satisfies the KS pencil in
every rank, as proposed in \cite[Conjecture~1.2]{KS}. In two particles
the folded residues of the bulk elliptic $qq$-character give the
position coefficients and determine the energy
(Proposition~\ref{prop:dell-folded-wilson}). At $\omega=0$ each elliptic genus reduces
to the equivariant Euler characteristic
\[
 \chi_T\!\left(\mathcal L_{\mathbf d},
                  \Lambda_{-\mu} T^*\mathcal L_{\mathbf d}\right)
\]
with multiplicative mass $\mu$. Its degree series is Shiraishi's
non-stationary Ruijsenaars function at oval~3. The identification of
its normalized stationary limit with the generic eRS chamber eigenfunction,
conjectured in \cite{QEllShiraishi}, is proved coefficientwise in all
ranks in Theorem~\ref{thm:ers-laumon-all-ranks}. Passing from multiplicative weights
to their additive cohomological limits replaces the Euler characteristic
by the localized tangent Chern polynomial integral at oval~6.
With Negu\c{t}'s prefactor the series solves the non-stationary
Calogero-Moser equation \eqref{eq:quantum-ecm-laumon}
\cite[Theorem~1.5]{QEllNegut}. This equation contains a derivative
in the winding parameter $p$. A fixed-$p$ eigenfunction requires a
further stationary specialization. Proposition~\ref{prop:laumon-genus-boundaries}
computes the two boundary limits of the elliptic genus, and
Section~\ref{sec:ers-laumon-K} discusses the stationary eRS problem.

Choose a position polarization. In logarithmic coordinates $X_i=e^{u_i}$
write $q_{\rm s}=e^\epsilon$ for the quantum shift and put
\[
 (T_i f)(X)=f(X_1,\ldots,q_{\rm s}X_i,\ldots,X_N),
 \qquad T_iX_j=q_{\rm s}^{\delta_{ij}}X_jT_i.
\]
In an additive position coordinate the corresponding elementary
translation is $u_i\mapsto u_i+\epsilon$. We reserve $t$ for a
multiplicative interaction parameter. In the flag-variety conventions
of \cite[\S3]{IntroReview} it is the cotangent torus weight or its
inverse, according to the polarization. The parameter $q_{\rm s}$ is the
weight of rotation of the source curve in the vertex function. The elliptic parameters $p$ and $\omega$ control periodicity in the
positions and momenta, respectively. In Figure~\ref{amsframe:diamond}
$w=\omega$ weights the momentum modes. Replacing the ordered shifts
by their commuting symbols $p_a$ gives the classical current at the apex.
On its $w=0$ boundary the momenta enter linearly in the first
Hamiltonian. On its $p=0$ boundary each momentum shift is weighted by
$w^{n(n-1)/2}$. In the two-particle sector of fixed total shift, the
remaining relative theta sum has elliptic parameter $w^2$
\cite[(3.14)--(3.18), version 3]{KS}. At the central oval $q$ acts
on the spectral coordinate of the oper, while $q_{\rm s}$ shifts a
particle position in the quantized system.

For an operator in which the coefficients stand to the left of the shifts,
the eigenvalue equation has the form
\begin{equation}
 \widehat H_r\Psi=E_r\Psi,\qquad
 \widehat H_r=\sum_{\nu}A_{r,\nu}(X)T_1^{\nu_1}\cdots T_N^{\nu_N}.
 \label{eq:quantum-coordinate-spectral}
\end{equation}
At the apex the current can instead give a generalized eigenvalue
equation $\widehat{\mathcal O}_r\Psi=E_r\widehat{\mathcal O}_0\Psi$.
Left inversion of $\widehat{\mathcal O}_0$ requires a space on which
it is invertible. A useful first check works already in a semiclassical
chart. With $\Psi(e^u)=e^{S(u)/\epsilon}(b(u)+O(\epsilon))$,
$b(u)\ne0$, a fixed shift $\nu$ gives
\[
 \frac{T^\nu\Psi}{\Psi}
 =\exp\!\left(\sum_i\nu_i\partial_{u_i}S\right)(1+O(\epsilon)).
\]
Thus, to leading order, the multiplicative momenta are
$P_i=e^{\partial_{u_i}S}$. With regular coefficient limits the equation
becomes $H_r(X,P)=E_r^{(0)}$. For an infinite current the same calculation
applies coefficientwise when each coefficient has finite shift support.
It recovers the characteristic level encoded by the top oper determinant
when the particle and oper normalizations agree. The spectral problem
also requires a choice of wavefunctions, for example symmetric
polynomials, meromorphic functions with fixed Bloch multipliers, or
formal series in an elliptic parameter. These choices determine which
eigenvalues actually occur.

The cotangent bundle $X_{\rm Fl}=T^*\mathrm{Fl}(\mathbb C^N)$
illustrates how geometry supplies this choice. Localize in the torus
weights $a_1,\ldots,a_N$ and choose a torus fixed flag $w\in S_N$.
Quasimap localization gives a vertex series for each $w$ in a chamber of
the K\"ahler variables. Including its degree-zero character gives a
wavefunction $\Psi_w$. Let $X_i$ be homogeneous K\"ahler coordinates,
so that their adjacent ratios, up to convention-dependent constants,
are the K\"ahler parameters. In the centered normalization choose
$t^{1/2}$ and set
\begin{equation}
 H_r^{\rm cen}=t^{-r(N-r)/2}
 \sum_{|I|=r}\prod_{i\in I,\ j\notin I}
 \frac{tX_i-X_j}{X_i-X_j}\prod_{i\in I} T_i,
 \qquad H_r^{\rm cen}\Psi_w=e_r(a_1,\ldots,a_N)\Psi_w .
 \label{eq:overview-flag-quantum}
\end{equation}
Here $e_r$ is the elementary symmetric polynomial. The convention in
which the subset sum has prefactor $t^{r(r-1)/2}$ multiplies
$H_r^{\rm cen}$ by $t^{r(N-1)/2}$ and rescales its eigenvalue by the
same factor. The fixed flag labels a local solution, while the unordered
$a_i$ determine its joint eigenvalues. One sees two consequences of
quasimap geometry at this oval. Quantum multiplication yields relations
among commuting elements of the quantum $K$-ring; the normalized
vertices solve difference equations in the K\"ahler variables. Taking the
semiclassical symbol of the latter recovers the same characteristic level
\cite{IntroReview,IntroKPSZ,IntroQKZ,QOverviewGLSM,QOverviewCycles}.

\paragraph{A two-particle check at a root of unity.}
The scalar equations can also return to a classical fiber by a finite
cycle of shifts. For $N=2$ and $q_{\rm s}=-1$ put
\[
 A_t(X,Y)=\frac{tX-Y}{t^{1/2}(X-Y)},\qquad B_t(X,Y)=A_t(Y,X).
\]
Then $H_1^{\rm cen}=A_tT_1+B_tT_2$ and $H_2^{\rm cen}=T_1T_2$.
Away from $X^2=Y^2$, the coefficient of $T_1T_2$ in $(H_1^{\rm cen})^2$
is $A_t(T_1B_t)+B_t(T_2A_t)=2$. Multiplying the coefficients of the
two equal shifts therefore gives the identity
\begin{equation}
 (H_1^{\rm cen})^2-2H_2^{\rm cen}
  =A_{t^2}(X^2,Y^2)T_1^2+B_{t^2}(X^2,Y^2)T_2^2 ,
 \label{eq:overview-adams}
\end{equation}
where $(t^2)^{1/2}=t$. The eigenvalue is
$(a_1+a_2)^2-2a_1a_2=a_1^2+a_2^2$. The full-cycle shifts are central
in the specialized difference algebra. In a Bloch sector their
multipliers furnish the momenta of the classical level at the squared
parameters. This is the order-two case of the complete-flag
Newton-Adams identities of \cite{QOverviewCycles}. At the level of the
vector-valued quantum difference connection, the eigenvalues of
full-cycle transport at a primitive root of order $\ell$ are given by
quantum multiplication at the $\ell$th powers of the equivariant and
K\"ahler parameters \cite{QOverviewRoots}. A generic vertex series may
have poles at such a root. The operator identity makes sense directly
after specializing its coefficients.

\paragraph{Reading the quantum problems down the diamond.}
At oval~1 (Section~\ref{sec:quantum-1}) both elliptic parameters enter a
single current. Sending the position parameter to zero retains its series in
momentum shifts (Section~\ref{sec:quantum-2}); sending the momentum parameter
to zero retains the elliptic coefficients of a finite family of difference
operators (Section~\ref{sec:quantum-3}). The two paths to oval~5 meet at
the flag-variety equation \eqref{eq:overview-flag-quantum}
(Section~\ref{sec:quantum-5}). The outer ovals on this row retain
elliptic dependence in momentum or in position, respectively
(Sections~\ref{sec:quantum-4} and~\ref{sec:quantum-6}).
At ovals~7 and~8, rational shifts and trigonometric differential operators
describe the two polarizations (Sections~\ref{sec:quantum-7}
and~\ref{sec:quantum-8}). The final rational differential problem is
treated in Section~\ref{sec:quantum-9}. At the elliptic ovals one must
also specify whether the elliptic parameter is fixed in the spectral equation. A
non-stationary equation differentiates or shifts a modulus as well as
acting on particle positions. Passing to a stationary eigenfunction
requires control of that additional operation and of the normalization
in the limit.

The two elliptic Ruijsenaars boundaries illustrate the distinction.
At oval~2 the elliptic Pieri rule gives a joint polynomial eigenbasis
indexed by all partitions of length at most $N$
(Theorem~\ref{thm:dual-all-rank-pieri}). The normalized difference
operators commute in every rank, and their additive-position limits
commute at oval~4 (Corollary~\ref{cor:dual-cm-ordered}). Scaling all rows of
the branching rule gives a joint wave for each strictly ordered real spectral
label and, at fixed total translation, $N-1$ locally independent energies.
The integral converges for $h>0$, $g/h>0$ and sufficiently small $|\omega|$
(Theorem~\ref{thm:oval-four-joint-wave}). For generic complex coupling it
also gives a formal germ in the spectral gaps and $\omega$
(Corollary~\ref{cor:oval-four-formal-gaps}).
At oval~3 the stationary
deformations of the Macdonald eigenfunctions are already known
\cite{QEllLNS}. Theorem~\ref{thm:ers-laumon-all-ranks} proves that
the normalized affine Laumon series gives the joint eigenfunction
coefficientwise in the specified chamber. Theorem~\ref{thm:ers-wilson-all-ranks} identifies its joint energies
with the coefficients of the normalized full Wilson line in every rank.
At the apex the left-normalized modes of the full double-elliptic
current commute at generic coupling in every rank, coefficientwise
in $\omega$ and with $p$ retained
(Theorem~\ref{thm:dell-full-quantum}). Theorem~\ref{thm:dell-all-rank-laumon} identifies the stationary
full-flag defect series as a formal joint eigenfunction at generic
framing and coupling in every rank.

\input{sections/rep-guide}

\subsection{Mirror symmetry and bispectral duality}
\label{sec:mirror-guide}
Reflection through the central column in Figure~\ref{fig:mirror-diamond}
interchanges the position and
momentum types. The pairs of distinct ovals are $(2,3)$, $(4,6)$
and $(7,8)$. In a mirror description one asks for an identification of
the varying reduced symplectic spaces and for its action on the
Hamiltonians. Even after a change of coordinates preserves the
two-form, one must compute which isospectral levels it sends to which
levels. For example, fixing period characters of a flat connection
and fixing the characteristic curve of its associated particle
matrix impose different equations on a family.

At the central oval the three-dimensional mirror symmetry of the
cotangent bundle of the flag variety exchanges equivariant and
K\"ahler parameters. In the XXZ equations these specify the sites
and the ratios of twists. On the particle side, bispectrality means
that a single kernel satisfies two eigenvalue problems, one in each
set of variables. At $7\leftrightarrow8$ the Heckman-Opdam kernel
satisfies the rational Ruijsenaars difference equations in the
spectral labels and the trigonometric Calogero-Moser differential
equations in the positions (Proposition~\ref{low:kernel}).
The reflection can also be read on the spin side. For the special
trigonometric Gaudin and XXX models of Mukhin, Tarasov and Varchenko,
a bispectral integral transform relates solutions of their Bethe
equations in the matching weight spaces \cite{MirrorMTV}.

The elliptic comparisons separate these questions. At $2$ the current
is diagonal in the elliptic Pieri basis, with eigenvalues given by
normalized theta products. At $3$ it acts by elliptic difference
operators in the positions. Both actions come from the same spherical
current.
At $4$ and $6$ the two ordered actions are opposite, but the equation
satisfied by the dual wave in its spectral labels is nonstationary.
Section~\ref{sec:mirror-bispectral} compares the classical levels,
the quantum operators and the kernels separately
(Table~\ref{tab:elliptic-mirror}).

\subsection{Structure of the paper}
Sections~\ref{sec:oval1}--\ref{sec:oval9} follow the numbering of the
ovals. Each summary gives an entry point to the corresponding system.
In each section $N$ is the oper rank
and the number of particles. The proper minors give Bethe equations.
On an ordinary elliptic spectral cover the top Wronskian gives the
position divisor and the spectral line gives the particle matrix.
The polynomial pencils and magnetic theta determinants encode the
levels directly. Where a spin realization is known, its weight sector
fixes the root counts.

Section~\ref{sec:oval1} starts with a finite cyclic translation on an
Abelian surface and obtains the double-elliptic current. We recover
the flag by a parabolic modification and the Poisson bracket on the
unmarked quotient. The two elliptic limits give different spectral
groups (Section~\ref{sec:surface-mirror}).
Section~\ref{sec:oval2} treats the dual elliptic Ruijsenaars system,
the zero-weight condition, and the dynamical parameter of the Felder-Varchenko transfer problem.
Section~\ref{sec:oval3} treats ordinary elliptic Ruijsenaars by evaluating
Baker-Akhiezer sections at marked points of its spectral cover. Across
the middle row, Section~\ref{sec:oval4} studies elliptic differential
opers with prescribed Floquet characters, Section~\ref{sec:oval5}
the multiplicative difference opers for trigonometric Ruijsenaars, and
Section~\ref{sec:oval6} the elliptic Calogero-Moser system.
Sections~\ref{sec:oval7} and~\ref{sec:oval8} give the rational
Ruijsenaars and trigonometric Calogero-Moser systems. Their two
limits meet at the rational Calogero-Moser system in
Section~\ref{sec:oval9}. Each elliptic section distinguishes its formal
spectral results from the problem of imposing analytic boundary conditions.
Section~\ref{sec:mirror-bispectral} follows the horizontal reflections,
from the mirror symmetry of the flag variety to the comparison of
elliptic particle levels and their quantum spectral problems.
Table~\ref{tab:elliptic-mirror} summarizes the elliptic comparisons.

Several proofs use results from later sections. Theorem~\ref{thm:dell-all-rank-laumon}
starts from the stationary regularity of Theorem~\ref{thm:ers-laumon-stationary}.
Theorem~\ref{thm:dell-spherical-current} uses the Pieri rule of
Theorem~\ref{thm:dual-all-rank-pieri}. For the Hall current in
Theorem~\ref{thm:dell-hall-current}, the rotation at $\omega=0$
fixes the normalization of the two axes
(Theorem~\ref{rp:miki:inter}), and Lemma~\ref{rp:miki:sep}
gives the rank bound for each coefficient. The full formal
intertwiner enters Corollary~\ref{rep:wall-proper}.

For the period calculation in Theorem~\ref{thm:cm-ordered-periods},
the ordered integral of Theorem~\ref{rep:46-jet-integral} supplies
the initial frame. The Wronskian of Proposition~\ref{rep:46-scalar-wronskian}
proves independence of the continued branches. For the marked
exchanges in Proposition~\ref{prop:cm-period-exchange},
Propositions~\ref{rep:46-sharp-degree} and~\ref{rep:46-frame-divisor}
explain how to choose the local bases and why these choices
must vary.

Do the two paths around a square preserve the flag as well as the
characteristic polynomial? Our inverses from Bethe data apply
on the stated regular charts. Global inversion across their complements
and completeness of the formal waves in a prescribed analytic space
remain separate questions. Sections~\ref{rep:mirror}--\ref{rep:co-rotation}
compare the two elliptic Ruijsenaars actions, from the formal Miki
rotation to the question of descent over the parameter curves.
Section~\ref{rep:46-transform-global} compares the ordered
Calogero-Moser realizations at collisions and relates their theta
sections to the surface Wronskian. Appendices~\ref{sec:amsreader-theta}
and~\ref{app:apparency} collect the theta identities and the proof of
apparency for the one-point Fourier oper.

\subsection{Acknowledgments}
I thank Anton Zeitlin for his support, friendship, and collaboration over
the years, and Shamil Shakirov for our collaboration on the quantum
double-elliptic system. I acknowledge support from the Beijing Natural
Science Foundation (BJNSF) under grant IS26008.

\begin{samepage}
\subsection{AI statement}
I used the latest models available in OpenAI Codex at the time of writing
to formulate and test new conjectures, explore possible proofs, and check
calculations. I also used them to compare formulas with the cited literature,
draft and revise the exposition, and prepare the diagrams and \LaTeX{} source.
I take responsibility for the mathematical claims and their attribution.
\par\end{samepage}

\subsection*{Note added}
While preparing the final version of this manuscript, I learned of
an alternative proof of the formal commutativity of the quantum DELL
Hamiltonians in arbitrary rank (Theorem~\ref{thm:dell-full-quantum}).
As of December 21, 2026, Vladimir Roubtsov and Ilia Gaiur are
preparing a manuscript describing their proof.

%% file: figures/oval-diagram.tex
\newsavebox{\DiamondTitleBox}
\newsavebox{\DiamondCaptionBox}
\newsavebox{\DiamondDrawingBox}
\newlength{\DiamondGap}
\newlength{\DiamondMeasured}
\newif\ifDiamondMeasuring
\definecolor{diamondOrdStroke}{HTML}{806722}
\definecolor{diamondOrdFill}{HTML}{FCF8E9}
\definecolor{diamondAffStroke}{HTML}{236A62}
\definecolor{diamondAffFill}{HTML}{F0F7F5}
\definecolor{diamondNeutralStroke}{HTML}{66727A}
\definecolor{diamondNeutralFill}{HTML}{FAFAF8}

\newcommand{\DiamondOval}[3]{%
  \node[card,card #1] (v#1) at (position#1)
    {{\bfseries\hyperref[sec:oval#1]{#1.}\enspace #2}\par\smallskip #3};}
\newcommand{\DiamondEdge}[3]{%
  \expandafter\def\csname DiamondLabel#1#2\endcsname{#3}}
\newcommand{\DiamondNextCenter}[2]{%
  \expandafter\edef\csname DiamondCenter#2\endcsname{\the\dimexpr
    \csname DiamondCenter#1\endcsname-\DiamondGap
    -(\csname DiamondHeight#1\endcsname+\csname DiamondHeight#2\endcsname)/2\relax}}
\newcommand{\DiamondCenters}{%
  \def\DiamondCenterA{0pt}%
  \DiamondNextCenter{A}{B}\DiamondNextCenter{B}{C}%
  \DiamondNextCenter{C}{D}\DiamondNextCenter{D}{E}}
\newcommand{\DiamondDrawing}[1]{%
  \begin{tikzpicture}[x=1pt,y=1pt,
    card/.style={rounded corners=12pt,line width=.65pt,align=center,
      inner xsep=4pt,inner ysep=5pt,minimum height=58pt,
      outer sep=.35pt,font=\small},
    ordinary/.style={draw=diamondOrdStroke,fill=diamondOrdFill},
    affine/.style={draw=diamondAffStroke,fill=diamondAffFill},
    neutral/.style={draw=diamondNeutralStroke,fill=diamondNeutralFill},
    card 1/.style={affine,text width=272pt},
    card 2/.style={ordinary,text width=205pt},
    card 3/.style={affine,text width=205pt},
    card 4/.style={neutral,text width=141pt},
    card 5/.style={ordinary,text width=141pt},
    card 6/.style={affine,text width=141pt},
    card 7/.style={neutral,text width=205pt},
    card 8/.style={ordinary,text width=205pt},
    card 9/.style={neutral,text width=272pt}]
    \foreach \i/\x/\row in {1/0/A,2/-110/B,3/110/B,4/-157/C,5/0/C,
                               6/157/C,7/-110/D,8/110/D,9/0/E}
      \coordinate (position\i) at (\x,\csname DiamondCenter\row\endcsname);
    #1
    \ifDiamondMeasuring
      \foreach \i/\row in {1/A,2/B,3/B,4/C,5/C,6/C,7/D,8/D,9/E}{%
        \pgfextracty{\DiamondMeasured}{\pgfpointdiff
          {\pgfpointanchor{v\i}{south}}{\pgfpointanchor{v\i}{north}}}%
        \ifdim\DiamondMeasured>\csname DiamondHeight\row\endcsname\relax
          \expandafter\xdef\csname DiamondHeight\row\endcsname{\the\DiamondMeasured}%
        \fi}%
    \else
    \foreach \i/\j in {1/2,1/3,2/4,2/5,3/5,3/6,4/7,5/7,5/8,6/8,7/9,8/9}{%
      \draw[->,>=stealth,draw=diamondNeutralStroke,line width=.7pt,
        shorten <=1pt,shorten >=1pt] (v\i) --
        coordinate[midway] (edge\i\j) (v\j);
      \ifcsname DiamondLabel\i\j\endcsname
        \node[fill=white,text=black!83,inner xsep=1.6pt,inner ysep=.8pt,
          font=\scriptsize,align=center] (label\i\j) at (edge\i\j)
          {\csname DiamondLabel\i\j\endcsname};
      \fi}%
    \fi
  \end{tikzpicture}}
\NewDocumentEnvironment{DiamondPlate}{m m +m +b}{%
  \begin{figure}[!p]
    \sbox{\DiamondTitleBox}{\scshape\Large #1}%
    \setbox\DiamondCaptionBox=\vbox{\caption[#1]{#3}\label{#2}}%
    \foreach \row in {A,B,C,D,E}{\expandafter\gdef\csname DiamondHeight\row\endcsname{0pt}}%
    \setlength{\DiamondGap}{95pt}\DiamondCenters
    \DiamondMeasuringtrue
    \sbox{\DiamondDrawingBox}{\DiamondDrawing{#4}}%
    \DiamondMeasuringfalse
    \setlength{\DiamondGap}{\dimexpr(\textheight
      -\ht\DiamondTitleBox-\dp\DiamondTitleBox
      -\ht\DiamondCaptionBox-\dp\DiamondCaptionBox
      -\DiamondHeightA-\DiamondHeightB-\DiamondHeightC
      -\DiamondHeightD-\DiamondHeightE-22pt)/4\relax}%
    \DiamondCenters
    \vbox{\offinterlineskip
      \hbox to \linewidth{\hfil\usebox{\DiamondTitleBox}\hfil}%
      \vskip 12pt
      \hbox to \linewidth{\hfil\DiamondDrawing{#4}\hfil}%
      \vskip 5pt
      \box\DiamondCaptionBox}%
  \end{figure}%
}{}

%% file: figures/portrait-atlas.tex
\begingroup
\definecolor{atlasInk}{HTML}{27333A}
\definecolor{atlasGrey}{HTML}{67767D}
\definecolor{atlasPhase}{HTML}{17549B}
\definecolor{atlasOrd}{HTML}{785B12}
\definecolor{atlasAff}{HTML}{15645C}
\definecolor{atlasOrdWash}{HTML}{FCF8E7}
\definecolor{atlasAffWash}{HTML}{F0F7F5}
\definecolor{atlasPaper}{HTML}{FBFAF8}
\def\atlasHbar{{\mathchar'26\mkern-9muh}}
\newsavebox{\atlasTitleBox}
\newsavebox{\atlasLegendBox}
\sbox{\atlasTitleBox}{\begin{minipage}{\linewidth}\centering
  {\scshape\Large The diamond of integrability\par}
  \vspace{3pt}
  {\small Phase spaces, magnetic spin systems and algebras in type $A$\par}
\end{minipage}}
\sbox{\atlasLegendBox}{\begin{minipage}{.985\linewidth}
\footnotesize
\textit{Reading an oval.}
The blue product gives the momentum factor followed by the position factor
for one particle. Reflection exchanges the two. Next come the oper
($G=\mathrm{SL}(N)$) and the magnetic model with its Wronskian relation.
The entries link to their constructions and the arrows to the limits.
Below the rule are the finite-rank algebra and its counterpart for varying
rank. A question mark indicates that a presentation remains open.
\par\smallskip
\textit{Algebra and geometry.}
DAHA denotes a double affine Hecke algebra, tCA and rCA the trigonometric
and rational Cherednik algebras, DIM the Ding-Iohara-Miki algebra and
DDCA a deformed double current algebra. In these labels $p$ denotes
the surviving elliptic parameter. At 1 both spherical algebras are completed
in the two elliptic parameters. At 2 and 3 we give the formal spherical
actions. The superscript $!$ denotes the opposite action under
evaluation. At 4 and 6, $\mathbf{SH}$ acts formally on the cover
in opposite orders. At 7, \emph{dual}
indicates the rational difference realization of the affine Yangian.
See Table~\ref{tab:particle-reps} for the modules and their domains.
\par\smallskip
\textit{Spectral scope.}
At 1 the cyclic theta model gives the Bethe equations \eqref{eq:theta-orbit-bethe}
through the surface $QQ$ relation \eqref{eq:theta-orbit-qq}. Its microscopic
spin-chain realization is open. At 3 the Felder permutation model acts on color assignments
at fixed sites. Its normalized small-step limit gives the Kronecker permutation
model at 6, equation~\eqref{eq:ecm-color-exchange}. For the corresponding
Wronskians, shifted Baker-Akhiezer (BA) evaluations give \eqref{eq:ers-ba-qq}
and their jets give the differential $qq$ relation \eqref{eq:ecm-ba-qq} at fixed sites.
Section~\ref{sec:oval6} also treats the one-point oper. In rank two the zeros
of a Lam\'e Bloch solution give its Hermite-Bethe roots.
For the diagram conventions see \cite{Diamond}.
\end{minipage}}
\newdimen\atlasYUnit
\atlasYUnit=\dimexpr\textheight-\ht\atlasTitleBox-\dp\atlasTitleBox
  -\ht\atlasLegendBox-\dp\atlasLegendBox-16pt\relax
\divide\atlasYUnit by 528
\par\nointerlineskip
\vbox{\offinterlineskip
\hbox to \linewidth{\hfil\usebox{\atlasTitleBox}\hfil}
\vskip7pt
\hbox to \linewidth{\hfil
\begin{tikzpicture}[x=1pt,y=\atlasYUnit,
  every node/.style={inner sep=0pt,outer sep=0pt},
  incidence/.style={->,>=stealth,draw=atlasGrey,line width=.6pt},
  heading/.style={text=atlasInk,font=\bfseries\small},
  data/.style={text=atlasInk,font=\footnotesize},
  guide/.style={text=atlasInk,font=\footnotesize,align=center}]
\newcommand{\atlasEdge}[4]{%
  \begin{scope}[shift={(#1,#2)},xscale=#3]
    \draw[incidence] (33.2,-46.5)--(44.8,-62.5);
    \node[overlay] at (39,-54.5)
      {\hyperref[#4]{\phantom{\rule{12pt}{13pt}}}};
  \end{scope}}
\atlasEdge{0}{436}{-1}{sec:boundary-1-2}\atlasEdge{0}{436}{1}{sec:boundary-1-3}
\atlasEdge{-78}{327}{-1}{sec:limit-2-4}\atlasEdge{-78}{327}{1}{sec:limit-2-5}
\atlasEdge{78}{327}{-1}{sec:limit-3-5}\atlasEdge{78}{327}{1}{sec:diamond-transport-limit}
\atlasEdge{-156}{218}{1}{sec:dualface}\atlasEdge{0}{218}{-1}{sec:limit-5-7}
\atlasEdge{0}{218}{1}{sec:limit-5-8}\atlasEdge{156}{218}{-1}{sec:limit-6-8}
\atlasEdge{-78}{109}{1}{sec:limit-7-9}\atlasEdge{78}{109}{-1}{sec:limit-8-9}
\def\atlasLocation#1#2#3#4{%
  \begin{scope}[shift={(#1,#2)}]
  \def\atlasStroke{#3}\def\atlasFill{#4}}
\def\atlasEnd{\end{scope}}
\newcommand{\atlasLink}[2]{\hyperref[#1]{\textcolor{atlasInk}{#2}}}
\newcommand{\atlasPhaseLink}[2]{\hyperref[#1]{\textcolor{atlasPhase}{$#2$}}}
\newcommand{\atlasCard}[7]{%
  \draw[draw=\atlasStroke,fill=\atlasFill,line width=.65pt,
        rounded corners=20pt] (-74,-46) rectangle (74,46);
  \node[heading] at (0,33) {\hyperref[sec:oval#1]{#1.\enspace\textcolor{atlasInk}{#2}}\enspace #3};
  \node[data] at (0,17) {#4};
  \node[data,align=center] at (0,1) {#5};
  \draw[draw=\atlasStroke,line width=.32pt,opacity=.55] (-51,-10)--(51,-10);
  \edef\atlasRep{\ifcase#1\or sec:dell-bernstein\or sec:daha-dual-ers\or sec:daha-ers\or rep:4\or low:5\or rep:6\or low:7\or low:8\or low:9\fi}%
  \edef\atlasVar{\ifcase#1\or thm:dell-hall-current\or rep:reversal\or rep:meromorphic\or rep:46-stable\or low:5\or rep:46-stable\or sec:oval7-yangian\or low:8\or low:9\fi}%
  \node[data] at (0,-18) {\atlasLink{\atlasRep}{#6}};
  \node[data] at (0,-34) {\atlasLink{\atlasVar}{#7}};}
\atlasLocation{0}{436}{atlasAff}{atlasAffWash}
\atlasCard{1}{DELL}
  {\atlasPhaseLink{sec:dell-classical-current}{\mathcal{E}_p\times\mathcal{E}_x}}
  {\atlasLink{sec:diamond-dell}{Marked surface oper}}
  {\atlasLink{eq:theta-orbit-bethe}{Cyclic theta model} $\cdot$ \atlasLink{eq:theta-orbit-qq}{surface $QQ$}}
  {Spherical DAHA}{Elliptic Hall algebra}
\atlasEnd
\atlasLocation{-78}{327}{atlasOrd}{atlasOrdWash}
\atlasCard{2}{dual eRS}
  {\atlasPhaseLink{sec:dual-ers-classical-level}{\mathcal{E}_p\times\mathbb C_x^\times}}
  {\atlasLink{sec:diamond-elliptic-difference}{Elliptic $(G,q)$-oper}}
  {\atlasLink{sec:dual-ers-periodic-xyz}{XYZ chain} $\cdot$ \atlasLink{eq:mon-dual-triangle}{$Q\mathfrak{Q}$}}
  {$\mathrm{el.trig.DAHA}_{\atlasHbar,c,p}$}{$\mathrm{eDIM}^{!}_{\atlasHbar,q,p}$}
\atlasEnd
\atlasLocation{78}{327}{atlasAff}{atlasAffWash}
\atlasCard{3}{eRS}
  {\atlasPhaseLink{sec:ers-spectral-coefficients}{\mathbb C_p^\times\times\mathcal{E}_x}}
  {\atlasLink{sec:ers-geometric-oper}{Shifted BA flag}}
  {\scriptsize \atlasLink{eq:felder-permutation-observables}{Felder permutation model} $\cdot$ \atlasLink{eq:ers-ba-qq}{shift $QQ$}}
  {$\mathrm{trig.el.DAHA}_{\atlasHbar,c,p}$}{$\mathrm{eDIM}_{\atlasHbar,q,p}$}
\atlasEnd
\atlasLocation{-156}{218}{atlasGrey}{atlasPaper}
\atlasCard{4}{dual eCM}
  {\atlasPhaseLink{eq:dual4-classical-quartic}{\mathcal{E}_p\times\mathbb C_x}}
  {\atlasLink{sec:diamond-differential}{Elliptic differential oper}}
  {\atlasLink{amsframe:gaudin-floquet}{Elliptic Gaudin} $\cdot$ \atlasLink{eq:dual-ecm-wronskian-qq}{differential $qq$}}
  {dual $\mathrm{rat.el.DAHA}_{\atlasHbar,c,p}$}{$\mathbf{SH}[[p]]$}
\atlasEnd
\atlasLocation{0}{218}{atlasOrd}{atlasOrdWash}
\atlasCard{5}{tRS}
  {\atlasPhaseLink{prop:oval-five-particle}{\mathbb C^\times\times\mathbb C^\times}}
  {\atlasLink{def:oval-five-oper}{$(G,q)$-oper}}
  {\atlasLink{eq:lower-root}{XXZ chain} $\cdot$ \atlasLink{eq:lower-QQ}{$QQ$}}
  {$\mathrm{DAHA}_{\atlasHbar,q}(X,Y)$}{$\DiamondToroidal$}
\atlasEnd
\atlasLocation{156}{218}{atlasAff}{atlasAffWash}
\atlasCard{6}{eCM}
  {\atlasPhaseLink{sec:ecm-fixed-ba-oper}{\mathbb C_p\times\mathcal{E}_x}}
  {\atlasLink{def:ecm-fixed-ba-oper}{BA jet flag at fixed sites}}
  {\scriptsize \atlasLink{eq:ecm-color-exchange}{Kronecker permutation model} $\cdot$ \atlasLink{eq:ecm-ba-qq}{$qq$}}
  {$\mathrm{rat.el.DAHA}_{\atlasHbar,c,p}$}{$\mathbf{SH}^{\mathrm{op}}[[p]]$}
\atlasEnd
\atlasLocation{-78}{109}{atlasGrey}{atlasPaper}
\atlasCard{7}{rRS}
  {\atlasPhaseLink{sec:rrs-particle-matrix}{\mathbb C_p^\times\times\mathbb C_x}}
  {\atlasLink{sec:lower-seven}{Trig.\ twisted $G$-oper}}
  {\atlasLink{eq:lower-trigroot}{Trig.\ Gaudin} $\cdot$ \atlasLink{eq:lower-diffQQ}{$qq^t$}}
  {$\mathrm{tCA}_{\atlasHbar,c}(x,Y)$}{dual $\DiamondYangian$}
\atlasEnd
\atlasLocation{78}{109}{atlasOrd}{atlasOrdWash}
\atlasCard{8}{tCM}
  {\atlasPhaseLink{eq:lower-eight}{\mathbb C_p\times\mathbb C_x^\times}}
  {\atlasLink{sec:lower-eight}{$(G,\epsilon)$-oper}}
  {\atlasLink{sec:tcm-xxx-spectrum}{XXX chain} $\cdot$ \atlasLink{prop:tcm-additive-qq}{$Qq$}}
  {$\mathrm{tCA}_{\atlasHbar,c}(X,y)$}{$\DiamondYangian$}
\atlasEnd
\atlasLocation{0}{0}{atlasGrey}{atlasPaper}
\atlasCard{9}{rCM}
  {\atlasPhaseLink{sec:rcm-spectral-level}{\mathbb C_p\times\mathbb C_x}}
  {\atlasLink{sec:lower-nine}{Rationally twisted $G$-oper}}
  {\atlasLink{sec:rcm-gaudin-equations}{Rational Gaudin} $\cdot$ \atlasLink{prop:rcm-differential-qq}{$qq$}}
  {$\mathrm{rCA}_{\atlasHbar,c}(x,y)$}{DDCA}
\atlasEnd
\node[guide] at (-153,433) {\atlasLink{atlas:position-limits}{\textsc{Down and left}}\\[3pt]
  \atlasLink{atlas:position-limits}{Position degenerates}\\
  \atlasLink{atlas:position-limits}{$\mathcal{E}_x\longrightarrow\mathbb C_x^\times\longrightarrow\mathbb C_x$}};
\node[guide] at (153,433) {\atlasLink{atlas:momentum-limits}{\textsc{Down and right}}\\[3pt]
  \atlasLink{atlas:momentum-limits}{Momentum degenerates}\\
  \atlasLink{atlas:momentum-limits}{$\mathcal{E}_p\longrightarrow\mathbb C_p^\times\longrightarrow\mathbb C_p$}};
\node[guide] at (-155,0) {\hyperref[sec:quantum-8]{\textcolor{atlasOrd}{\textsc{Ordinary Laumon}}}\\[3pt]
  \atlasLink{sec:dual-ers-elliptic-genera}{$2$}$\longrightarrow$\atlasLink{sec:quantum-5}{$5$}$\longrightarrow$\atlasLink{sec:quantum-8}{$8$}};
\node[guide] at (155,0) {\hyperref[sec:ers-laumon-K]{\textcolor{atlasAff}{\textsc{Affine Laumon}}}\\[3pt]
  \atlasLink{sec:quantum-1}{$1$}$\longrightarrow$\atlasLink{sec:ers-laumon-K}{$3$}$\longrightarrow$\atlasLink{sec:quantum-6}{$6$}};
\end{tikzpicture}\hfil}
\vskip7pt
\hbox to \linewidth{\hfil\usebox{\atlasLegendBox}\hfil}}
\endgroup

%% file: figures/particle-hamiltonians.tex
\begin{DiamondPlate}{Two-body Hamiltonians}{amsframe:diamond}{%
Ovals~1, 2 and~4 give the relative Hamiltonian after dividing out
the common momentum.
At~1 the genus-two theta is written in the relative coordinates of
\cite[(3.10)--(3.13), v3]{KS} and the translated frame
\eqref{eq:plate-reciprocal-theta}. Here $p=e^{\pi i\tau}$, so the
KS current has parameters $(p_{\rm KS},w_{\rm KS})=(p^2,w)$ and coupling $t$. At~2 and~4, $T_0,T_{1/2}$ are the
momentum theta series with integral and half-integral summation indices.
At~3, $\eta$ is the additive lift of the DELL coupling $t$.
Multiplying $X=x_1/x_2=e^{2\pi i(u_1-u_2)}$ by $t$ shifts $u_1-u_2$ by $\eta$.
Here $\theta_1(z)=\vartheta_1(z\mid\tau)$
is the odd Jacobi theta for the lattice $\mathbb Z+\tau\mathbb Z$.
On $3\to6$, $F_\tau=\pi i+\theta_1'(u_1-u_2)/\theta_1(u_1-u_2)$.
The upper sign is for particle~1. Write $\xi_i=e^{2\pi i u_i}$. Along the additive position limit,
$\xi_i=1+bc_i$ and $g=-h_7$.
At~5, $q=1+abh$. On $5\to8$,
$(f_1,f_2)=\epsilon(\xi_1,-\xi_2)/(\xi_1-\xi_2)$. The $v_i$ at~6, 8 and~9
are additive particle momenta. Section~\ref{sec:two-body-edge-limits}
restores the common momentum on the outgoing arrows and computes the energy shift at the node.}
\DiamondOval{1}{DELL}{%
  $\displaystyle H=
     \frac{\Theta^{(2)}_{\frac12,\frac12}
                   \!\left(\frac{x_2}{x_1},\frac{p_2}{p_1}\,\middle|\,p,t,w\right)}
          {\Theta^{(2)}_{\frac12,0}
                   \!\left(\frac{x_2}{x_1},\frac{p_2}{p_1}\,\middle|\,p,t,w\right)}$}
\DiamondOval{2}{dual eRS}{%
  $\displaystyle H=\frac{\tfrac{x_2}{x_1}T_{1/2}\bigl(\tfrac{p_2}{p_1}\bigr)
                              -T_{1/2}\bigl(\tfrac{p_2}{t^2p_1}\bigr)}
                        {\tfrac{x_2}{x_1}T_0\bigl(\tfrac{p_2}{p_1}\bigr)
                              -T_0\bigl(\tfrac{p_2}{t^2p_1}\bigr)}$\\[2pt]
  {\footnotesize $T_\beta(z)=\sum_{\ell\in\mathbb Z+\beta}
             w^{\ell^2-\beta^2}z^\ell,\quad\beta=0,\tfrac12$}}
\DiamondOval{3}{eRS}{%
  {\footnotesize $\displaystyle
    \begin{aligned}
    H={}&e^{\pi i\eta}\frac{\theta_1(u_1-u_2+\eta)}{\theta_1(u_1-u_2)}\,p_1\\
        &+e^{-\pi i\eta}\frac{\theta_1(u_1-u_2-\eta)}{\theta_1(u_1-u_2)}\,p_2
    \end{aligned}$}\\[2pt]
  {\footnotesize $t=e^{2\pi i\eta}$}}
\DiamondOval{4}{dual eCM}{%
  {\footnotesize $\displaystyle H=\frac{\mathcal D T_{1/2}(V)}
        {\mathcal D T_0(V)},\quad V=\frac{p_2}{p_1}$}\\[2pt]
  {\footnotesize $\mathcal D=c_2-c_1+2gV\partial_V$}}
\DiamondOval{5}{tRS}{%
  {\footnotesize $\displaystyle H=\frac{q^{-1}\xi_1-\xi_2}{\xi_1-\xi_2}\,P_1+
       \frac{\xi_1-q^{-1}\xi_2}{\xi_1-\xi_2}\,P_2$}}
\DiamondOval{6}{eCM}{%
  {\footnotesize $\displaystyle H=\frac{v_1^2}{2}+\frac{v_2^2}{2}
      +\nu^2\wp(u_1-u_2\mid\tau)$}}
\DiamondOval{7}{rRS}{%
  $\displaystyle H=\left(1+\frac{h_7}{c_2-c_1}\right)P_1+
        \left(1-\frac{h_7}{c_2-c_1}\right)P_2$}
\DiamondOval{8}{tCM}{%
  $\displaystyle H=\frac{v_1^2}{2}+\frac{v_2^2}{2}
     +\frac{\epsilon^2}{4\sin^2\!\bigl(\pi(u_1-u_2)\bigr)}$}
\DiamondOval{9}{rCM}{%
  $\displaystyle H=\frac{v_1^2}{2}+\frac{v_2^2}{2}-\frac{h^2}{(c_2-c_1)^2}$}
\DiamondEdge{1}{2}{$p\to0$}
\DiamondEdge{1}{3}{$w\to0$}
\DiamondEdge{2}{4}{$b\to0,\ X=\xi_1/\xi_2$\\$t=(1-bg)^{-1}$}
\DiamondEdge{2}{5}{$w\to0$\\$q=t^{-1}$}
\DiamondEdge{3}{5}{$p\to0$\\$q=t^{-1}$}
\DiamondEdge{3}{6}{$a\to0,\quad\eta/a\to i\nu$\\$\log p_{1,2}=av_{1,2}\mp\eta F_\tau$}
\DiamondEdge{4}{7}{$w\to0$}
\DiamondEdge{5}{7}{$b\to0$\\$q=1+bh_7$}
\DiamondEdge{5}{8}{$a\to0,\ q=1+a\epsilon$\\$a^{-1}\log P_i\to v_i+f_i$}
\DiamondEdge{6}{8}{$p\to0$\\$\epsilon=2\pi\nu$}
\DiamondEdge{7}{9}{$a\to0,\ h_7=ah$\\$a^{-1}\log P_{1,2}\to v_{1,2}\mp h/(c_2-c_1)$}
\DiamondEdge{8}{9}{$b\to0,\ \epsilon=bh$\\$2\pi i u_i=\log(1+bc_i)$}
\end{DiamondPlate}

%% file: figures/spin-diamond.tex
\begin{DiamondPlate}{Two-site Bethe equations in the magnetic frame}{amsframe:spin}{%
Write $\mathcal{E}_\rho=\mathbb C/(\mathbb Z+\rho\mathbb Z)$, $p=e^{\pi i\tau}$,
$w=\omega=e^{2\pi i\tau_\omega}$, with $\tau,\tau_\omega\in\mathbb H$.
Oval~1 uses lifted coordinates on the Abelian surface of
Section~\ref{sec:diamond-dell}. Here $\lambda=e^{2\pi i y}$, $\chi_i=e^{2\pi i q_i}$ and
$\sigma(z,\lambda)=(z-\tau,t\lambda)$ with $t=e^{2\pi i\eta}$.
The first relation holds on the zero divisor of $Q=s_2$. On $1\to2$,
$\lambda^{-1}=e^{2\pi i v}$ takes the limiting row arguments
$\lambda,t\lambda$ in the translated chart to $v,v-\eta$. The ordering of
the twists $\xi_1,\xi_2$ starts with the retained second surface column.
Theta products and $\zeta_A=\vartheta'/\vartheta$ use compatible
period lifts. At~3 and~6 the first minor after clearing its poles has $s_1+s_2=t_1+t_2+u_1$ in $\mathcal{E}_\tau$,
where $u_1$ lies under the first marked spectral point.
On $3\to6$ the spectral and evaluation coordinates and the ordered
site lifts are reflected as in Section~\ref{sec:limit-3-5}.
A star indicates reconstruction from the marked spectral data.
At~6, $\nu_{\rm BA}$ is the holomorphic Lax coupling.
In the lower square $z=1+au$, $\xi_i=1+bc_i$, $q=1+abh$,
$\Delta=c_2-c_1$. Section~\ref{sec:spin-edge-parameters} gives the limits.}
  \DiamondOval{1}{Cyclic theta model}{%
    $\chi_1Q(\sigma^{-1}u)W(u)+\chi_2Q(\sigma u)W(\sigma^{-1}u)=0$\\[2pt]
    $W(u)=\chi_2s_1(u)Q(\sigma u)-\chi_1s_1(\sigma u)Q(u)$\\[2pt]
    $\displaystyle Q(u)=\sum_{n\in\mathbb Z}(-\lambda P_2)^n
      \omega^{n(n-1)/2}\,\vartheta_3(z-2q_2-2n\eta\mid2\tau)$\\[2pt]
    {\footnotesize $u=(z,y)\in\mathbb C^2,\quad q_i,\eta\in\mathbb C,\quad
       \lambda,P_i,\chi_i\in\mathbb C^\times$}}
  \DiamondOval{2}{XYZ chain}{%
    $\displaystyle\prod_{j=1}^2
       \frac{\vartheta(s-a_j-\gamma)}{\vartheta(s-a_j)}=\frac{\xi_2}{\xi_1}$\\[3pt]
    {\footnotesize $s,a_j,\gamma\in \mathcal{E}_{\tau_\omega},\quad \xi_i\in\mathbb C^\times$}}
  \DiamondOval{3}{Felder permutation model}{%
    {\footnotesize $\displaystyle
      \frac{\lambda_2 Q(s_b+\eta)}{\lambda_1 Q(s_b-\eta)}
       =-\prod_{j=1}^2
      \frac{\vartheta(s_b-t_j)\vartheta(s_b+\eta-z_j)}
           {\vartheta(s_b-\eta-t_j)\vartheta(s_b-z_j)}$}\\[2pt]
    {\footnotesize $Q(v)=\prod_{\ell=1}^2\vartheta(v-s_\ell)$}\\[2pt]
    {\footnotesize $v,s_b,t_j,z_j,\eta\in \mathcal{E}_\tau,\quad\lambda_i\in\mathbb C^\times$}}
  \DiamondOval{4}{Elliptic Gaudin}{%
    {\footnotesize $\zeta_A(s-a_1)+\zeta_A(s-a_2)=-2c$}\\[3pt]
    {\footnotesize $s,a_j\in \mathcal{E}_{\tau_\omega},\quad c\in\mathbb C$}}
  \DiamondOval{5}{XXZ chain}{%
    $\displaystyle\prod_{j=1}^2
      \frac{1-s/a_j}{1-s/(q a_j)}=q\frac{\xi_1}{\xi_2}$\\[3pt]
    {\footnotesize $s,a_j,q,\xi_i\in\mathbb C^\times$}}
  \DiamondOval{6}{Kronecker \mbox{permutation model}}{%
    {\footnotesize $\sum_{j=1}^2\!\left[\zeta_A(s_b-t_j)+\zeta_A(s_b-z_j)\right]$}\\[1pt]
    {\footnotesize $=2\zeta_A(s_b-s_{3-b})+\gamma_1-\gamma_2$}\\[2pt]
    {\footnotesize $s_b,t_j,z_j\in \mathcal{E}_\tau,\quad\gamma_i\in\mathbb C$}}
  \DiamondOval{7}{Trigonometric Gaudin}{%
    $\displaystyle \frac{\delta_7-1}{s}
      +\frac{1}{s-a_1}+\frac{1}{s-a_2}=0$\\[3pt]
    {\footnotesize $s,a_j\in\mathbb C^\times,\quad\delta_7\in\mathbb C$}}
  \DiamondOval{8}{XXX chain}{%
    $\displaystyle
      \frac{(s-a_1)(s-a_2)}
           {(s-a_1-\epsilon)(s-a_2-\epsilon)}=\frac{\xi_1}{\xi_2}$\\[3pt]
    {\footnotesize $s,a_j,\epsilon\in\mathbb C,\quad\xi_i\in\mathbb C^\times$}}
  \DiamondOval{9}{Rational Gaudin}{%
    $\displaystyle \delta_9+\frac1{s-a_1}+\frac1{s-a_2}=0$\\[3pt]
    {\footnotesize $s,a_j,\delta_9\in\mathbb C$}}
  \DiamondEdge{1}{2}{$p\to0,\quad e^{2\pi i s}=P_2$\\
    $\gamma=-\eta,\quad \xi_2/\xi_1=\chi_1/\chi_2$}
  \DiamondEdge{1}{3}{$w\to0$\textsuperscript{$*$}}
  \DiamondEdge{2}{4}{$\gamma\to0$\\$\xi_2/\xi_1=e^{2\gamma c}$}
  \DiamondEdge{2}{5}{$w\to0$\\$q=e^{2\pi i\gamma}$}
  \DiamondEdge{3}{5}{$p\to0$\textsuperscript{$*$}\\$q=t^{-1}$}
  \DiamondEdge{3}{6}{$\eta\to0$\\$\eta^{-1}\log\lambda_i\to\gamma_i$}
  \DiamondEdge{4}{7}{$w\to0$\\$\delta_7=c/(\pi i)$}
  \DiamondEdge{5}{7}{$b\to0$\\$\delta_7=\Delta/(ah)$}
  \DiamondEdge{5}{8}{$a\to0$\\$\epsilon=bh$}
  \DiamondEdge{6}{8}{$p\to0$\textsuperscript{$*$}\\$\epsilon=2\pi i\nu_{\rm BA}$}
  \DiamondEdge{7}{9}{$a\to0$\\$a\delta_7=\delta_9$}
  \DiamondEdge{8}{9}{$b\to0$\\$\delta_9=\Delta/h$}
\end{DiamondPlate}

%% file: figures/oper-diamond.tex
\begin{DiamondPlate}{Opers and their flags}{fig:oper-diamond}{%
At~1 take the common kernel of the first $k$ orbit rows. On a curve
take the span of the first $k$ translates or jets on the regular locus.
At~3 and~6 the spectral line $\mathcal L_x=\mathcal M_0
\otimes\pi^*\mathcal O_{\mathcal{E}}([x]-[0])$ varies on the spectral
cover at fixed marked points $P_a$. The normalized section allows a
simple pole at $P_+$, and evaluation gives the flag on the $x$-curve.
Write $u_a=\pi(P_a)$, $B_\delta=\mathcal O_{\mathcal{E}}([\delta]-[0])$ and
$\lambda_a=\lambda(P_a)$. The evaluated sections at~3 and the stripped
sections $\chi_a=e^{-x\gamma_a}\psi_0(x,P_a)$ at~6 have period
multipliers $(1,e^{2\pi i u_a})$. At~6, $\gamma_a=
\lambda(P_a)/\nu+\vartheta'(u_a)/\vartheta(u_a)$.
The starred arrows degenerate spectral data in the Baker-Akhiezer
(BA) frame. Their comparison with a polynomial Miura flag also needs
the marking described in Section~\ref{sec:geometric-edges}. The lower
arrows use the two-parameter chart \eqref{eq:lower-whole-square}.}

\DiamondOval{1}{Marked cyclic surface oper}{%
  Deck group $\mathbb Z/N$ on $A$,\quad
  $\sigma(z,y)=(z-\tau,y+\eta)$\\
  Orbit row $\bigl(\xi_a^j s_a(\sigma^j u)\bigr)_a$,
  \quad$\xi_a=e^{2\pi i q_a}$\\
  $N-1$ marked columns, top theta line of type $(1,N)$}

\DiamondOval{2}{Elliptic $q$-oper}{%
  $\mathcal{E}=\mathbb C^\times/\omega^{\mathbb Z}$,\quad $[z]\mapsto[qz]$\\
  $(T^j s)_a(z)=\xi_a^j s_a(q^jz)$\\
  Theta frame $s_a(\omega z)=C_a z^{-d}s_a(z)$}

\DiamondOval{3}{Elliptic BA difference flag}{%
  $\mathcal L_x\mapsto\mathcal L_{x+\delta}
       \simeq\mathcal L_x\otimes\pi^*B_\delta$ in $\operatorname{Pic}(C)$\\
  $x\mapsto x-\eta$,\quad $(T f)_a(x)=\lambda_a f_a(x-\eta)$\\
  Orbit entries $\lambda_a^j\psi_0(x-j\eta,P_a)$}

\DiamondOval{4}{Elliptic Floquet oper}{%
  $D_a=\partial_u+c_a$, jets $D_a^j s_a$\\
  $s_a(u+1)=A_a s_a(u)$\\
  {\footnotesize $s_a(u+\tau)=B_a e^{-2\pi i d u}s_a(u)$}}

\DiamondOval{5}{Multiplicative $q$-oper}{%
  $z\in\mathbb C^\times$, \ $z\mapsto qz$\\
  $(T^j s)_a(z)=\xi_a^j s_a(q^j z)$\\
  Cyclic polynomial section}

\DiamondOval{6}{Elliptic differential oper}{%
  $\mathcal L_x\mapsto\mathcal L_{x+\delta}$\\
  $f_a(x)\mapsto e^{b\gamma_a} f_a(x+b)$\\
  BA jets $(\partial_x+\gamma_a)^j\chi_a$\\
  Divisor $Nm[0]$ in the one-point family}

\DiamondOval{7}{Trigonometric differential oper}{%
  $s_a(z)\mapsto e^{b g_a}s_a(e^b z)$, \ $b\in\mathbb C$\\
  Generator $z\partial_z+g_a$ on $\mathbb C^\times$\\
  Weighted action through one turn gives $e^{2\pi i g_a}$}

\DiamondOval{8}{Additive difference oper}{%
  $z\in\mathbb A^1$,\quad $z\mapsto z+\epsilon$\\
  $(T^j s)_a(z)=\xi_a^j s_a(z+j\epsilon)$\\
  Cyclic polynomial section}

\DiamondOval{9}{Rational differential oper}{%
  $s_a(z)\mapsto e^{b g_a}s_a(z+b)$, \ $b\in\mathbb C$\\
  Generator $\partial_z+g_a$ and polynomial jets on $\mathbb A^1$\\
  Double pole at $\infty$ for generic twist}
\DiamondEdge{1}{2}{$p\to0$\\theta orbit on $\mathcal{E}_{\tau_\omega}$}
\DiamondEdge{1}{3}{$\omega\to0$\\cokernel line}
\DiamondEdge{2}{4}{$h\to0$\\theta jets}
\DiamondEdge{2}{5}{$\omega\to0$\\polynomial sections}
\DiamondEdge{3}{5}{$p\to0$\\nodal gluing$^*$}
\DiamondEdge{3}{6}{$\eta\to0$\\BA jets}
\DiamondEdge{4}{7}{$\omega\to0$\\logarithmic jets}
\DiamondEdge{5}{7}{$b\to0$\\logarithmic jets}
\DiamondEdge{5}{8}{$a\to0$\\additive shift}
\DiamondEdge{6}{8}{$p\to0$\\nodal jets$^*$}
\DiamondEdge{7}{9}{$a\to0$\\zoom at $z=1$}
\DiamondEdge{8}{9}{$b\to0$\\ordinary jets}
\end{DiamondPlate}

%% file: figures/eigenfunction-diamond.tex
\begin{DiamondPlate}{Quantum particle eigenfunctions}{fig:eigenfunction-diamond}{%
Arrows indicate degenerations of the particle Hamiltonians.
Along $1\to3\to6$ the affine Laumon elliptic genus reduces first to a
$K$-theoretic Euler characteristic and then to its cohomological limit.
At oval~1 the stationary full-flag genus solves the double-elliptic spectral
pencil in every rank at generic framing and coupling
(Theorem~\ref{thm:dell-all-rank-laumon}). At
oval~3 the stationary wave is identified in every rank in
Theorem~\ref{thm:ers-laumon-all-ranks}. At oval~6 the cohomological
series gives a non-stationary equation.}

\DiamondOval{1}{\hyperref[sec:quantum-1]{DELL}}{%
\hyperref[thm:dell-all-rank-laumon]{\textcolor{black}{Affine Laumon elliptic genus}}\\
Stationary joint eigenfunction}

\DiamondOval{2}{\hyperref[sec:quantum-2]{dual eRS}}{%
\hyperref[thm:dual-all-rank-pieri]{\textcolor{black}{Joint polynomial eigenbasis}}\\
Elliptic Pieri branching}

\DiamondOval{3}{\hyperref[sec:quantum-3]{eRS}}{%
Elliptic deformations of Macdonald polynomials\\
\hyperref[eq:ers-laumon-character]{\textcolor{black}{Laumon $K$-theoretic Euler characteristic}}}

\DiamondOval{4}{\hyperref[sec:quantum-4]{dual eCM}}{%
\hyperref[thm:oval-four-joint-wave]{\textcolor{black}{Joint wave $\Phi_A$}}\\
Integral over interlacing rows}

\DiamondOval{5}{\hyperref[sec:quantum-5]{tRS}}{%
$K$-theory vertex\\
Truncations give\\
Macdonald polynomials $P_\lambda$}

\DiamondOval{6}{\hyperref[sec:quantum-6]{eCM}}{%
Elliptic deformations of Jack polynomials\\
\hyperref[eq:quantum-ecm-laumon]{\textcolor{black}{Laumon cohomological integral}}}

\DiamondOval{7}{\hyperref[sec:quantum-7]{rRS}}{%
Heckman-Opdam kernel}

\DiamondOval{8}{\hyperref[sec:quantum-8]{tCM}}{%
Quantum cohomology vertex\\
Truncations give Jack polynomials}

\DiamondOval{9}{\hyperref[sec:quantum-9]{rCM}}{%
Symmetric Dunkl kernel (type-$A$ Bessel function)}
\end{DiamondPlate}

%% file: figures/daha-diamond.tex
\begingroup
\newcommand{\dahaLink}[2]{\hyperref[#1]{\textcolor{black}{\mbox{#2}}}}
\newcommand{\dahaLaw}[2]{\dahaLink{#1}{$#2$}}
\begin{DiamondPlate}{Double affine Hecke algebras and their limits}{fig:daha-diamond}{%
Spherical currents and mixed relations. At~1 the same Hall
current gives the spherical operators in every rank. The two limits
at~2 and~3 are written in the dual and ordinary particle realizations.
At~2 the Bernstein relations hold on the full Laurent module.
The normalized theta product restricts to its symmetric summand.
The finite Hecke generators have eigenvalues $t,-1$.
At~4, 6, 7 and~8 the first commutator is for $i\ne j$. The second
uses the sum over all indices to determine the diagonal term.
The local actions at~4 and~6 reverse products, with $i'=N+1-i$ at~6.
The differential realization at~8 gives the relations at~7 under
$w_i=-d\mathsf Z_i$, $U_i=X_i$ and $k=c/d$. The arrows indicate
limits of the particle systems.}

\DiamondOval{1}{\dahaLink{sec:dell-bernstein}{DELL}}{%
  \dahaLink{thm:dell-spherical-current}{Spherical DAHA and elliptic Hall algebra}\\[2pt]
  \dahaLaw{dbr:hall-law}{\rho_N(\mathcal H_{\rm Hall}(v))=J^{-1}\mathcal H_{p,\omega}(v)J}\\[2pt]
  \dahaLaw{dbr:four}{[H_r,H_s]=0,\qquad H_N=t^{\binom N2}T_1\cdots T_N}}

\DiamondOval{2}{\dahaLink{sec:daha-dual-ers}{dual eRS}}{%
  \dahaLink{eq:daha-dual-lift}{\footnotesize Transported DAHA and spherical current}\\[2pt]
  \dahaLaw{thm:daha-dual-ers}{[\mathsf Y_i,\mathsf Y_j]=0,\quad
     \mathsf T_i\mathsf Y_{i+1}\mathsf T_i=t\mathsf Y_i}\\[2pt]
  \dahaLaw{thm:daha-dual-ers}{\mathcal H_{0,\omega}(v)=
  \left.\frac{\prod_i\Theta_\omega(v\mathsf Y_i)}
  {[v^0]\prod_i\Theta_\omega(v\mathsf Y_i)}\right|_{\rm sym}}}

\DiamondOval{3}{\dahaLink{sec:daha-ers}{eRS}}{%
  \dahaLink{rep:spherical}{Spherical DAHA in positions}\\[2pt]
  \dahaLaw{eq:daha-ers-spherical}{\mathcal H_{p,0}(v)=\sum_{r=0}^N(-v)^r\mathsf D_r(p)}\\[2pt]
  \dahaLaw{eq:daha-ers-spherical}{[\mathsf D_r(p),\mathsf D_s(p)]=0}}

\DiamondOval{4}{\dahaLink{rep:4}{dual eCM}}{%
  \dahaLink{rep:46-sheaf}{Dual $\mathrm{rat.el.DAHA}$}\\
  \dahaLink{rep:46-ordered}{Transported graded DAHA}\\[2pt]
  \dahaLaw{eq:dual-cm-mixed-law}{[\widehat c_i,\widehat U_j]=g\widehat U_{\min(i,j)}S_{ij}}\\[2pt]
  \dahaLaw{eq:dual-cm-mixed-law}{[\widehat c_i,\sum_k\widehat U_k]=-h\widehat U_i}}

\DiamondOval{5}{\dahaLink{low:5}{tRS}}{%
  \dahaLink{low:hecke}{Type-$A$ DAHA}\\[2pt]
  \dahaLaw{low:Y}{\mathsf T_i X_i\mathsf T_i=tX_{i+1}}\\[2pt]
  \dahaLaw{low:Y}{\mathsf T_i Y_{i+1}\mathsf T_i=tY_i}\\[2pt]
  \dahaLaw{low:5-cyclic}{\Omega X_1\Omega^{-1}=QX_N}}

\DiamondOval{6}{\dahaLink{rep:6}{eCM}}{%
  \dahaLink{rep:46-sheaf}{$\mathrm{rat.el.DAHA}$}\\
  \dahaLink{rep:46-anti}{Elliptic Cherednik sheaf}\\[2pt]
  \dahaLaw{eq:ecm-daha-mixed}{[D^x_{i'},Y_j]=-gY_{\min(i,j)}s_{ij}}\\[2pt]
  \dahaLaw{eq:ecm-daha-mixed}{[D^x_{i'},\sum_k Y_k]=hY_i}}

\DiamondOval{7}{\dahaLink{low:7}{rRS}}{%
  \dahaLink{low:demazure}{Degenerate DAHA in additive coordinates}\\[2pt]
  \dahaLaw{low:graded}{[w_i,U_j]=cU_{\min(i,j)}S_{ij}}\\[2pt]
  \dahaLaw{low:graded}{[w_i,\sum_k U_k]=-dU_i}}

\DiamondOval{8}{\dahaLink{low:8}{tCM}}{%
  \dahaLink{low:trig}{Trigonometric Cherednik algebra}\\[2pt]
  \dahaLaw{low:trig}{[\mathsf Z_i,X_j]=-kX_{\min(i,j)}s_{ij}}\\[2pt]
  \dahaLaw{low:trig}{[\mathsf Z_i,\sum_\ell X_\ell]=X_i}}

\DiamondOval{9}{\dahaLink{low:9}{rCM}}{%
  \dahaLink{low:rat}{Rational Cherednik algebra}\\[2pt]
  \dahaLaw{low:rat}{[y_i,x_j]=-ks_{ij}\ (i\ne j),\qquad
      [y_i,x_i]=\hbar+k\sum_{\ell\ne i}s_{i\ell}}}

\DiamondEdge{1}{2}{$p\to0$}
\DiamondEdge{1}{3}{$\omega\to0$}
\DiamondEdge{2}{5}{$\omega\to0$}
\DiamondEdge{3}{5}{$p\to0$}
\end{DiamondPlate}
\endgroup

%% file: figures/mirror-diamond.tex
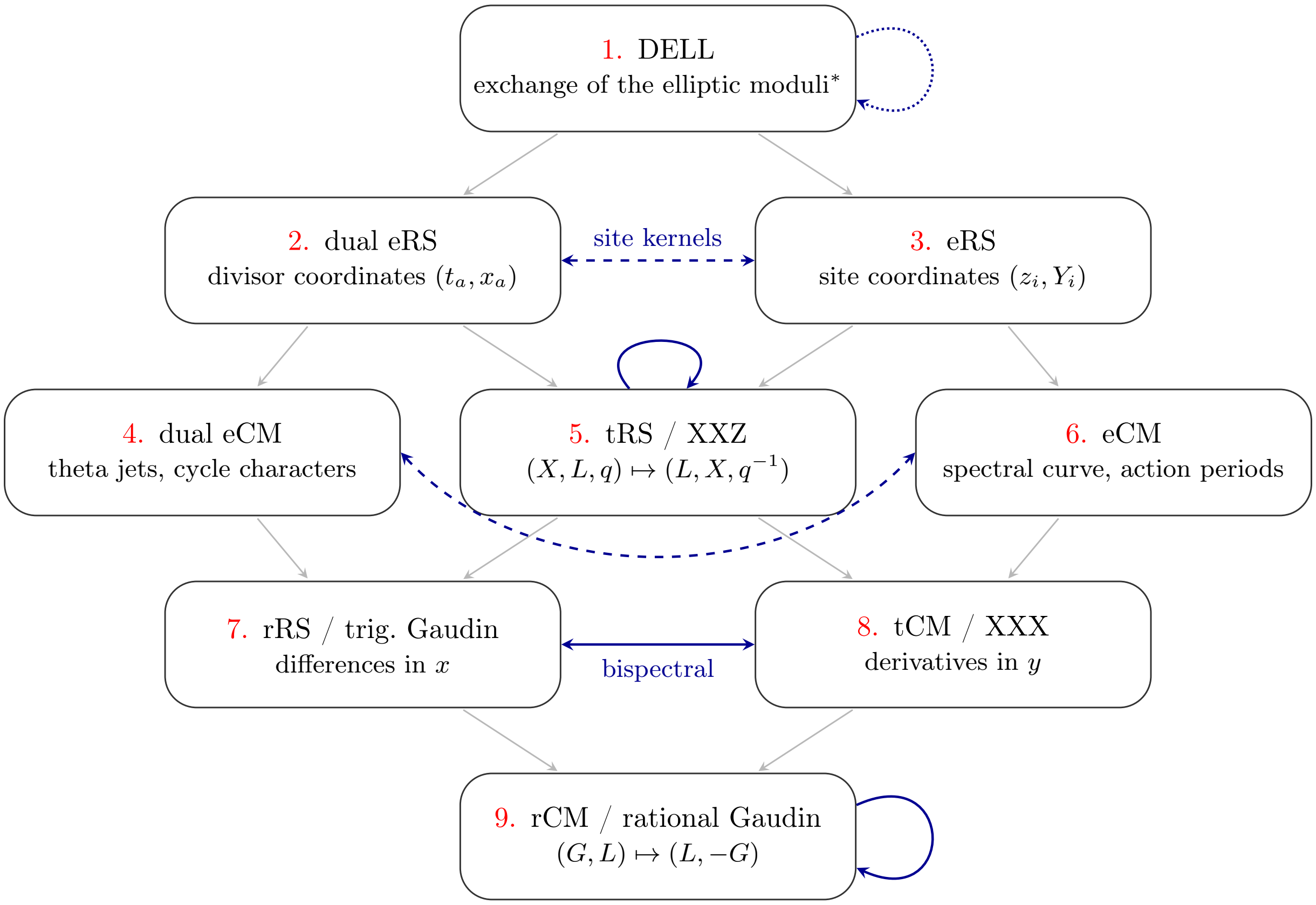
\begin{figure}[!htbp]
\centering
\begin{tikzpicture}[x=1pt,y=1pt,
  oval/.style={draw=black!80,rounded corners=11pt,line width=.55pt,
    minimum width=138pt,minimum height=44pt,inner xsep=3pt,inner ysep=3pt,
    align=center,font=\small},
  limit/.style={->,>=stealth,draw=black!28,line width=.55pt,
    shorten <=1pt,shorten >=1pt},
  mirror/.style={draw=blue!57!black,line width=.85pt,>=stealth},
  elliptic/.style={mirror,dashed},
  apex/.style={mirror,densely dotted}]
  \node[oval] (m1) at (0,268) {\hyperref[sec:oval1]{1.}\enspace DELL\\
    {\footnotesize exchange of the elliptic moduli$^*$}};
  \node[oval] (m2) at (-103,201) {\hyperref[sec:oval2]{2.}\enspace dual eRS\\
    {\footnotesize divisor coordinates $(t_a,x_a)$}};
  \node[oval] (m3) at ( 103,201) {\hyperref[sec:oval3]{3.}\enspace eRS\\
    {\footnotesize site coordinates $(z_i,Y_i)$}};
  \node[oval] (m4) at (-159,134) {\hyperref[sec:oval4]{4.}\enspace dual eCM\\
    {\footnotesize theta jets, cycle characters}};
  \node[oval] (m5) at (   0,134) {\hyperref[sec:oval5]{5.}\enspace tRS / XXZ\\
    {\footnotesize $(X,L,q)\mapsto(L,X,q^{-1})$}};
  \node[oval] (m6) at ( 159,134) {\hyperref[sec:oval6]{6.}\enspace eCM\\
    {\footnotesize spectral curve, action periods}};
  \node[oval] (m7) at (-103,67) {\hyperref[sec:oval7]{7.}\enspace rRS / trig.\ Gaudin\\
    {\footnotesize differences in $x$}};
  \node[oval] (m8) at ( 103,67) {\hyperref[sec:oval8]{8.}\enspace tCM / XXX\\
    {\footnotesize derivatives in $y$}};
  \node[oval] (m9) at (0,0) {\hyperref[sec:oval9]{9.}\enspace rCM / rational Gaudin\\
    {\footnotesize $(G,L)\mapsto(L,-G)$}};

  \foreach \i/\j in {1/2,1/3,2/4,2/5,3/5,3/6,4/7,5/7,5/8,6/8,7/9,8/9}
    \draw[limit] (m\i) -- (m\j);
  \draw[elliptic,<->] (m2.east) -- node[midway,above=1pt,
    font=\footnotesize,text=blue!57!black]{site kernels} (m3.west);
  \draw[elliptic,<->] (m4.east) .. controls +(+44pt,-48pt)
    and +(-44pt,-48pt) .. (m6.west);
  \draw[mirror,<->] (m7.east) -- node[midway,below=1pt,
    font=\footnotesize,text=blue!57!black]{bispectral} (m8.west);
  \draw[mirror,->] ([xshift=-10pt]m5.north) .. controls +(-19pt,+22pt)
    and +(+19pt,+22pt) .. ([xshift=10pt]m5.north);
  \foreach \vertex/\stroke in {m1/apex,m9/mirror}{
    \draw[\stroke,->] (\vertex.9) .. controls +(+35pt,+16pt)
      and +(+35pt,-16pt) .. (\vertex.-9);}
\end{tikzpicture}
\caption{Mirror symmetry and bispectrality, following
\cite[Figs.~12--13]{IntroGK} and \cite[Fig.~5]{QEllBKK}.
Light gray arrows show the degenerations. Blue arrows mark dualities
within each row. Section~\ref{sec:mirror-bispectral} discusses these
reflections on particle levels, on eigenfunctions and on spin spectra.
At~5 the punctured-torus $S$ transformation sends
$(M,T)$ to $(T,M^{-1})$ in oriented holonomies
\eqref{eq:punctured-torus-S}. In the quiver mirror frame the wall
exchanges XXZ sites and twists and the position and Lax spectra of tRS.
At $7\leftrightarrow8$ the same Heckman-Opdam function
solves the equations in $x$ and $y$. At~9 the matrix exchange preserves
the rational Calogero-Moser rank-one condition
(Section~\ref{amsframe:lower-mirror}). The elliptic RS site-kernel map
satisfies $\sum_a dt_a\wedge d\log x_a=\sum_i dz_i\wedge d\log Y_i$
on the chart of Section~\ref{sec:dual2-exact-symplectic}.
The dashed CM arrow compares a connection with fixed monodromy
to a spectral curve with fixed action periods. Identifying those
two prescriptions for a Hamiltonian level remains open
(Sections~\ref{sec:oval4} and~\ref{sec:oval6}). For the formal
quantum actions the same arrow pairs the corrected coordinates with
the elliptic integrals by~\eqref{rep:46-paired}.
$^*$The dotted loop exchanges the two elliptic moduli in the
classical two-body DELL family \cite{DualCMBMMM,QUpMM}. For $N>2$ a periodic brane web suggests
a spin-DELL dual \cite[\S3]{QUpInoz}. Section~\ref{sec:mirror-apex}
compares this proposal with the KS Hamiltonians.}
\label{fig:mirror-diamond}
\end{figure}

%% file: sections/particle-limits.tex
\subsection{Classical Hamiltonians and their twelve limits}
\label{sec:two-body-edge-limits}
The two-body current of~\cite[\S3]{KS} has two elliptic limits.
Degenerating the position curve gives dual elliptic Ruijsenaars.
Degenerating the momentum curve gives ordinary elliptic Ruijsenaars.
To compare the Hamiltonians farther down the diamond we must also
track the common momentum factor and the energy subtracted in an
additive limit.

Write $H_j$ for the Hamiltonian denoted by $H$ in oval~$j$ of
Figure~\ref{amsframe:diamond}. The relative position has three
descriptions along $6\to8\to9$. On the elliptic curve it is
$x=u_1-u_2$ on an additive lift. On the cylinder it is the ratio
$s=\xi_1/\xi_2=e^{2\pi i x}$, with $\xi_i=e^{2\pi i u_i}$.
In the additive chart $\xi_i=1+bc_i$ this ratio is
$s=1-b\Delta+O(b^2)$, where $\Delta=c_2-c_1$. This sign fixes the
ordering of the two rRS weights at~7.

In the current formulas write $y_i=p_i$ for the two ordered
momenta, to distinguish them from the elliptic parameter $p$. In the lower ovals
$P_i$ is a multiplicative momentum, $B_i$ its first additive
coefficient, and $v_i$ the shifted momentum in the quadratic energy.
In this subsection and Figure~\ref{amsframe:diamond} we abbreviate
$p_{\rm fig}=e^{\pi i\tau}$ to $p$. With the notation of
\cite[(3.2)--(3.3), (3.10)--(3.11), v3]{KS} and of
Section~\ref{sec:quantum-1}, the parameter dictionary is
\[
 p_{\rm KS}=p_{\rm fig}^{\,2}=e^{2\pi i\tau},\qquad
 w_{\rm KS}=w=\omega,\qquad t_{\rm KS}=t=e^{2\pi i\eta}.
\]
In particular $p_{\rm fig}^{\,k(k-1)}=p_{\rm KS}^{\,k(k-1)/2}$.
The momentum weight of a single shift of degree $n$ is
$w^{n(n-1)/2}$. Grouping the shifts at fixed total degree gives the
relative theta series $T_\beta$ at oval~2, with weight
$w^{l^2-\beta^2}$. Thus in the genus-two period matrix of KS
(3.11) the momentum period $\tau_2$ satisfies
$e^{2\pi i\tau_2}=w^2$, while the current and its elliptic genus use $w$
\cite[\S4.1, v3]{KS}.

Use the signed modes $O(z)=\sum_r(-z)^rO_r$ in the figure.
Their classical ratio is $O_1/O_0$ and their quantum ordering is
$\widehat O_0^{-1}\widehat O_1$.
All ratios below are on the chart where their
denominators are nonzero. At fixed power of $w$ the mode sums are
finite, so the specializations also hold coefficientwise in $w$.

To identify the two theta functions at the apex, set $X=x_1/x_2$,
$R=y_1/y_2$ and retain the center. In the multiplicative convention
$\theta(Y\mid p)=\sum_{k\in\mathbb Z}(-Y)^k p^{k(k-1)}$ the signed
modes of the current are
\[
 O_r=\sum_{m+n=r} w^{[m(m-1)+n(n-1)]/2}
           \theta(t^{m-n}X\mid p)y_1^my_2^n .
\]
To compare signs and momenta, let $\pi_i$ be the classical symbols of the
KS shifts and choose $t^{1/2}=e^{\pi i\eta}$. Set
$y_1=t^{-1/2}\pi_1$ and $y_2=t^{1/2}\pi_2$. The odd prefactor in the KS
theta satisfies
\[
 (t^{m-n}X)^{-1/2}\pi_1^m\pi_2^n=X^{-1/2}y_1^my_2^n.
\]
Consequently the classical KS coefficient of $z^r$ is
$(-1)^rX^{-1/2}O_r$. The common $X^{-1/2}$ cancels in the quotient.
For the same shift symbols, \eqref{eq:qup-dell-gauge} gives the
monic first Hamiltonian $t^{1/2}O_1/O_0$ in rank two.

In squared multiplicative arguments $U,V$ the normalized theta of
\cite[(3.10), v3]{KS}, expressed in $p=p_{\rm fig}$, is
\begin{equation}\label{eq:plate-ks-theta}
 \vartheta_{\alpha,\beta}(U,V\mid p,t,w)
 =\sum_{\substack{k\in\mathbb Z+\alpha\\ l\in\mathbb Z+\beta}}
 p^{k^2-\alpha^2}w^{l^2-\beta^2}t^{2kl}(-U)^k V^l .
\end{equation}
Choose compatible logarithms. In the $r$th mode put $n=r-m$,
$l=m-r/2$, and write $k=j-1/2$ in the theta sum with index $j$.
For $r=0,1$ this gives
$O_r=(-X)^{1/2}(y_1y_2)^{r/2}
\vartheta_{1/2,r/2}(X,tR\mid p,t,w)$.
The common half-power cancels in $O_1/O_0$.
The plate uses the relative coordinates $U=x_2/x_1$, $V=y_2/y_1$.
In these coordinates define the translated genus-two theta by
\begin{equation}\label{eq:plate-reciprocal-theta}
 \Theta^{(2)}_{\alpha,\beta}(U,V\mid p,t,w)
       =\vartheta_{\alpha,\beta}(U,V/t\mid p,t,w).
\end{equation}
Indeed, reversing $(k,l)$ to $(-k,-l)$ in both series takes
$(X,tR)$ to $(U,V/t)$ on reciprocal logarithmic lifts.
The choice of lift of $-U$ contributes the same scalar to both
characteristics, since their first index is $1/2$. Thus the quotient
in the figure is $H_1=(O_1/O_0)/C$, where
$C=\exp[(\log y_1+\log y_2)/2]$. The quotients at~1, 2 and~4 depend
only on relative momenta and agree with the full Hamiltonians on $C=1$.
To restore the center, multiply both momenta of the relative pair by
$C$. Every mode of index $r$ picks up $C^r$. In particular the
displayed relative Hamiltonian times $C$ is the Hamiltonian used on
the unreduced boundaries $1\to3$, $2\to5$ and $4\to7$.
The change $(m,n)\mapsto(m+1,n+1)$ gives
$O_{r+2}=w^r y_1y_2 O_r$. Thus the quadratic coefficient of the
normalized current is $D=O_2/O_0=y_1y_2$. Fixing this center leaves
one relative Hamiltonian $H=O_1/O_0$. In the $z^r$ convention of
\cite[(3.7), (3.12)]{KS} its sign is reversed.
On the unreduced space we can also take the quadratic combination
\[
 J_2=\tfrac12 H^2-D
 =y_1y_2\left\{\frac12
   \left[\frac{\vartheta_{1/2,1/2}(X,tR\mid p,t,w)}
               {\vartheta_{1/2,0}(X,tR\mid p,t,w)}\right]^2-1\right\}.
\]
Here quadratic means degree two under simultaneous multiplication of
$y_1,y_2$ by a scalar. At $w=0$, if $\lambda_1,\lambda_2$
are the two spectral roots, $J_2=(\lambda_1^2+\lambda_2^2)/2$.
The elliptic current at finite $w$ has higher modes related by the
same recurrence. The prescription $J_2=H^2/2-D$ uses only its first
two normalized coefficients. Along $1\to3\to6$ the expansion below
has $H=2+a\Pi+a^2U+O(a^3)$, $D=e^{a\Pi}$, where $\Pi=v_1+v_2$,
$U=H_6-\nu^2c_\tau$ and
$c_\tau=\vartheta_1'''(0)/(3\vartheta_1'(0))$. It follows that
\[
 J_2=1+a\Pi+2a^2U+O(a^3),\qquad
 H_6=\lim_{a\to0}\frac{J_2-1-a\Pi}{2a^2}+\nu^2c_\tau .
\]

\paragraph{The two elliptic boundaries and their common trigonometric limit.}
For $1\to2$ set $p=0$ with $w,t,X,y_i$ fixed. Since
$\theta(v\mid0)=1-v$, the coefficient of $(-z)^{m+n}$ splits into
the difference of two products. With
$\theta_w(v)=\sum_{k\in\mathbb Z}(-v)^kw^{k(k-1)/2}$ we obtain
\[
 O(z)=\theta_w(zy_1)\theta_w(zy_2)
       -X\theta_w(zty_1)\theta_w(zy_2/t).
\]
Equivalently, the modes $r=0,1$ are
\[
 O_0=\sum_m w^{m^2}R^m(1-Xt^{2m}),\qquad
 O_1=y_2\sum_m w^{m(m-1)}R^m(1-Xt^{2m-1}).
\]
It is convenient to display the common momentum and the relative
momentum separately. Define
\[
  T_\beta(R)=\sum_{\ell\in\mathbb Z+\beta}
                 w^{\ell^2-\beta^2}R^\ell ,
  \qquad \beta=0,\tfrac12 .
\]
With $\sqrt{y_1y_2}\,R^{1/2}=y_1$ and $(t^2R)^\ell=t^{2\ell}R^\ell$,
the two modes give the dual eRS Hamiltonian
\[
 H=\sqrt{y_1y_2}\,
 \frac{T_{1/2}(R)-X T_{1/2}(t^2R)}
      {T_0(R)-X T_0(t^2R)} .
\]
In particular, both particle momenta enter the half-integral series.
Since $T_\beta(V)=T_\beta(V^{-1})$ on reciprocal lifts, the same
quotient in the coordinates of oval~2 is
\[
 H_2=\frac{\tfrac{x_2}{x_1}T_{1/2}(\tfrac{y_2}{y_1})
                    -T_{1/2}(\tfrac{y_2}{t^2y_1})}
           {\tfrac{x_2}{x_1}T_0(\tfrac{y_2}{y_1})
                    -T_0(\tfrac{y_2}{t^2y_1})}=\frac{H}{C}.
\]
It also follows directly from \eqref{eq:plate-reciprocal-theta} at
$p=0$, where the two surviving $k$ indices are $\pm1/2$.
For $1\to3$ set $w=0$ at fixed $p,t,X,y_i$. Only $m,n\in\{0,1\}$
remain and $O(z)/O_0=1-zH_3+z^2y_1y_2$. Put $X=e^{2\pi i x}$,
$t=e^{2\pi i\eta}$ and $p=e^{\pi i\tau}$. Write $\theta_1(z)$ for
the odd Jacobi theta $\vartheta_1(z\mid\tau)$. The Fourier series gives
$\theta(e^{2\pi iz}\mid p)=-i p^{-1/4}e^{\pi iz}\theta_1(z)$.
Thus, after restoring the common momentum,
\begin{equation}\label{eq:plate-ers-odd}
 \begin{aligned}
 H_3&=\frac{\theta(tX\mid p)}{\theta(X\mid p)}\,y_1
           +\frac{\theta(X/t\mid p)}{\theta(X\mid p)}\,y_2\\
    &=e^{\pi i\eta}\frac{\theta_1(x+\eta)}{\theta_1(x)}\,y_1
           +e^{-\pi i\eta}\frac{\theta_1(x-\eta)}{\theta_1(x)}\,y_2 .
 \end{aligned}
\end{equation}
The two exponential factors in oval~3 keep track of the original
ordering of the momenta.

The two incoming arrows at~5 now give the same coefficients term by
term. On $2\to5$, $T_0(V)\to1$ and $T_{1/2}(V)\to V^{1/2}+V^{-1/2}$.
Multiply $H_2$ by $C$ and use $CV^{-1/2}=y_1$, $CV^{1/2}=y_2$.
On $3\to5$, $\theta_1(x\pm\eta)/\theta_1(x)$ tends to
$\sin\pi(x\pm\eta)/\sin\pi x$. Multiplication by $e^{\pm\pi i\eta}$
gives $(1-Xt^{\pm1})/(1-X)$. Whether $p$ or $w$ tends to zero first,
\[
 H_5=\frac{(1-tX)y_1+(1-X/t)y_2}{1-X}
     =\frac{s/q-1}{s-1}\,P_1+\frac{s-1/q}{s-1}\,P_2 ,
\]
where $s=X$, $q=t^{-1}$ and $(P_1,P_2)=(y_1,y_2/t)$. The second
coefficient of the pencil is $D_5=y_1y_2=q^{-1}P_1P_2$.

\paragraph{The additive position limit with elliptic momentum.}
On $2\to4$ take $X=(1+bc_1)/(1+bc_2)$, $t=(1-bg)^{-1}$ and $b\to0$, fixing
$d=c_1-c_2\ne0$, $g,w,y_i$. Divide all modes by $1-X$.
The coefficient of $w^{[m(m-1)+n(n-1)]/2}y_1^m y_2^n$ tends to
\[
 \frac{1-Xt^{m-n}}{1-X}
   \longrightarrow 1+\frac{g(m-n)}{d}.
\]
Put $D_R=R\,\partial_R$. Since $m-n=2\ell$, the limiting
symbol of \eqref{eq:qup-dualcm} is
\[
  \frac{C_1}{C_0}=
     \sqrt{y_1y_2}\,
     \frac{(d+2gD_R)T_{1/2}(R)}{(d+2gD_R)T_0(R)} .
\]
In reciprocal coordinates $U=1-bd+O(b^2)$ and
$V/t^2=V(1-2bg)+O(b^2)$. Hence
\[
 U T_\beta(V)-T_\beta(V/t^2)
     =b\,(c_2-c_1+2gV\partial_V)T_\beta(V)+O(b^2).
\]
Cancelling $b$ between the two characteristics gives the quotient at~4,
\[
 H_4=\frac{\mathcal D T_{1/2}(V)}{\mathcal D T_0(V)},\qquad
 \mathcal D=\Delta+2gV\partial_V,\quad V=y_2/y_1,\quad\Delta=c_2-c_1.
\]
In arbitrary rank the same cancellation takes place between determinants.
Divided differences of the translated theta rows converge to the
differential rows, and their common determinant factor cancels in the ratio
\cite[(6.30)--(6.31)]{ZotovKS2026}. Section~\ref{sec:dual2-to-oval4-limits}
gives this limit with the coupling retained.

For $4\to7$ set $g=-h_7$, $P_i=y_i$ and let $w\to0$. The denominator
tends to $\Delta$ and the numerator to
$(\Delta+g)V^{1/2}+(\Delta-g)V^{-1/2}$. Restoring $C$ gives
\begin{equation}\label{eq:plate-rrs-energy}
 H_7=\left(1+\frac{h_7}{\Delta}\right)P_1+
     \left(1-\frac{h_7}{\Delta}\right)P_2 .
\end{equation}
In the current normalization the limiting modes are
$C_0=1$, $C_1=H_7$, $C_2=P_1P_2$.

\paragraph{The additive momentum limit at fixed elliptic position.}
On $3\to6$ write $x=u_1-u_2$, $X=e^{2\pi i x}$,
$p=e^{\pi i\tau}$ and $t=e^{2\pi i\eta}=(1+a\epsilon)^{-1}$.
Put $\kappa=\lim_{a\to0}\eta/a=i\nu$, so $\epsilon=-2\pi i\kappa$.
Let $v_i$ be conjugate to $u_i$, and write
$\ell_\tau(x)=\vartheta_1'(x\mid\tau)/\vartheta_1(x\mid\tau)$
in the period-$1,\tau$ convention. Set
\[
 y_1=e^{a v_1-\eta(\ell_\tau(x)+\pi i)},\qquad
 y_2=e^{a v_2+\eta(\ell_\tau(x)+\pi i)},\qquad \Pi=v_1+v_2.
\]
The logarithmic momenta acquire opposite shifts depending on $x$,
and $y_1y_2=e^{a\Pi}$. In \eqref{eq:plate-ers-odd} the shifts
$\mp\pi i\eta$ in $\log y_i$ cancel the printed phases. The two contributions to $H_3$
are $e^{a v_i\mp\eta\ell_\tau}\vartheta_1(x\pm\eta)/\vartheta_1(x)$,
with the upper sign for $i=1$. Hence
\[
 H_3=2+a\Pi+a^2\left[\tfrac12(v_1^2+v_2^2)+
       \kappa^2\ell_\tau'(x)\right]+O(a^3).
\]
With $c_\tau=\vartheta_1'''(0)/(3\vartheta_1'(0))$,
$\ell_\tau'=-\wp+c_\tau$. We obtain the full two-particle Hamiltonian
\[
 H_6=\lim_{a\to0}\frac{H_3-2-a\Pi}{a^2}+\nu^2c_\tau
      =\frac{v_1^2}{2}+\frac{v_2^2}{2}+\nu^2\wp(x\mid\tau),
 \qquad x=u_1-u_2 .
\]
Indeed $v_1du_1+v_2du_2=\Pi\,d((u_1+u_2)/2)+P\,dx$ for
$P=(v_1-v_2)/2$. The kinetic energy is $\Pi^2/4+P^2$, giving the
relative Hamiltonian on $\Pi=0$.

For $6\to8$ keep $x,v_1,v_2,\nu$ fixed and let $p\to0$.
Since $\ell_0(x)=\pi\cot\pi x$ and $c_0=-\pi^2/3$, the potential
tends to $\nu^2(\pi^2\csc^2\pi x-\pi^2/3)$. Set
$s=\xi_1/\xi_2=e^{2\pi i x}$ and $\epsilon=-2\pi i\kappa=2\pi\nu$.
The sine identity $\csc^2\pi x=-4s/(s-1)^2$ gives
\begin{equation}\label{eq:plate-nodal-energy}
 H_8=\frac{v_1^2}{2}+\frac{v_2^2}{2}-\epsilon^2\frac{s}{(s-1)^2}
     =\lim_{p\to0}H_6+\pi^2\nu^2/3 .
\end{equation}
To obtain the same kinetic energy from the oper, expand
$P_i=1+aB_i+O(a^2)$ on the $p=0$ edge. Thus $B_i$ is the first
coefficient of a multiplicative oper momentum. With
$\ell_0=\pi i(s+1)/(s-1)$, the two momenta
$(P_1,P_2)=(y_1,y_2/t)$ above give
\begin{equation}\label{eq:plate-tcm-momenta}
 v_1=B_1-\epsilon\,\frac{s}{s-1},\qquad
 v_2=B_2+\epsilon\,\frac{1}{s-1}.
\end{equation}
These are precisely the diagonal entries of the Zoo tCM matrix
\cite[(2.35)]{Zoo}. Its two off-diagonal entries have product
$-\epsilon^2s/(s-1)^2$. Thus its second power sum divided by two
is $H_8$. The elementary symmetric coefficient is
\[
 \det L_8=B_1B_2+\epsilon\frac{B_1-sB_2}{s-1}
          =\tfrac12\Pi^2-H_8,\qquad \Pi=v_1+v_2 .
\]
For comparison, let $K_3(\lambda)=\lambda^2-H_3\lambda+y_1y_2$.
Its limit at $\lambda=1+au$ is
\[
 \lim_{a\to0}a^{-2}K_3(1+au)=u^2-\Pi u+\tfrac12\Pi^2-H_6+\nu^2 c_\tau .
\]
Thus both routes from~3 to~8 give the same monic polynomial,
including its scalar term and its dependence on the center momentum.
In the holomorphic Baker-Akhiezer convention of
Section~\ref{sec:diamond-transport-limit} the coupling is
$\nu_{\rm BA}=-\kappa$ and the small parameter is
$\eta/\nu_{\rm BA}=-a+O(a^2)$. Its nodal step
$2\pi i\nu_{\rm BA}=-2\pi i\kappa=\epsilon$ includes the reflection
of the spectral coordinate.

\paragraph{Both paths through the lower square.}
Let $K_j(\lambda)=\det(\lambda I-L_j)$. At~5 one has
$K_5=\lambda^2-H_5\lambda+q^{-1}P_1P_2$.
For $5\to7$ set $s=(1+bc_1)/(1+bc_2)$, $q=1+bh_7$ and take
$b\to0$ at fixed $P_i,c_i,h_7$. The two coefficients of $P_i$
tend respectively to $(c_1-c_2-h_7)/(c_1-c_2)$ and
$(c_2-c_1-h_7)/(c_2-c_1)$. To check their ordering directly,
the last product formula of \cite[(3.46)]{Zoo} reads
$(L_7)_{ij}=P_i\ell_j(c_i-h_7)$, where $\ell_j(c_k)=\delta_{jk}$
are the linear interpolation polynomials. It gives
\begin{equation}\label{eq:plate-rrs-matrix}
 L_7=
 \begin{pmatrix}
   P_1(1+h_7/\Delta)&-P_1h_7/\Delta\\
   P_2h_7/\Delta&P_2(1-h_7/\Delta)
 \end{pmatrix},\qquad \Delta=c_2-c_1 .
\end{equation}
Its diagonal entries also follow from the momenta of
\cite[(4.16)--(4.17)]{Zoo}. The opposite signs of their shifts
are fixed by the ordered differences $c_i-c_j$. Their sum gives
the rational RS Hamiltonian \eqref{eq:plate-rrs-energy}. The determinant
is $P_1P_2$, just as on $4\to7$.
For $5\to8$ keep $s$ fixed and set $q=1+a\epsilon$,
$P_i=1+aB_i$, $\lambda=1+au$. Direct expansion gives
\[
 \lim_{a\to0}a^{-2}K_5(1+au)
 =u^2-(B_1+B_2-\epsilon)u
       +B_1B_2+\epsilon\frac{B_1-sB_2}{s-1}.
\]
The same limit holds for $P_i=1+aB_i+O(a^2)$, since
$L_5=I+O(a)$ and its first derivative determines the scaled pencil.
By \eqref{eq:plate-tcm-momenta} the coefficient of $-u$ is
$v_1+v_2$ and the constant term is $v_1v_2+\epsilon^2s/(s-1)^2$.
The quadratic energy is therefore exactly $H_8$ in
\eqref{eq:plate-nodal-energy}, including the sign of the interaction.

On $7\to9$ take $h_7=ah$, $P_i=1+aB_i$,
$\lambda=1+au$ at fixed $c_i,h$. The identity
\[
 a^{-2}K_7(1+au)=(u-B_1)(u-B_2)
           +h\frac{B_2-B_1}{\Delta}(1+au)
\]
gives the rational CM pencil. More explicitly, its matrix is
$\lim_{a\to0}(L_7-I)/a$. By \eqref{eq:plate-rrs-matrix} the diagonal
momenta and the off-diagonal product are
\begin{equation}\label{eq:plate-rcm-momenta}
 v_1=B_1+\frac{h}{\Delta},\qquad
 v_2=B_2-\frac{h}{\Delta},\qquad
 (L_9)_{12}(L_9)_{21}=-\frac{h^2}{\Delta^2}.
\end{equation}
This is the rank-two normalization of \cite[(4.21), (4.23)]{Zoo}.
The quadratic particle energy is therefore
\[
 H_9=\frac{v_1^2}{2}+\frac{v_2^2}{2}-\frac{h^2}{\Delta^2}
     =\tfrac12(B_1+B_2)^2-\det L_9,\qquad \Delta=c_2-c_1 .
\]
On $8\to9$ choose the branch of the logarithm with $\log 1=0$ and set
$2\pi i u_i=\log(1+bc_i)$ and $\epsilon=bh$.
In this chart $s=e^{2\pi i(u_1-u_2)}=(1+bc_1)/(1+bc_2)$.
The shifts in \eqref{eq:plate-tcm-momenta} tend to those
in \eqref{eq:plate-rcm-momenta}, and exactly
\[
 \frac{\epsilon^2s}{(s-1)^2}
 =\frac{h^2(1+bc_1)(1+bc_2)}{(c_1-c_2)^2}.
\]
Thus \eqref{eq:plate-nodal-energy} tends to $H_9$. At fixed $b$ the position
differentials satisfy $(2\pi i/b)\,du_i=dc_i/(1+bc_i)$.
With this rescaling the symplectic form also
tends to the one in the additive coordinates $(c_i,v_i)$.
Both paths preserve the entire monic quadratic. In particular one
can take the quadratic energy limit directly in the two RS invariants.
Writing $D_j=\det L_j$ and $J_{2,j}=H_j^2/2-D_j$, one has
\[
 \lim_{a\to0}\frac{J_{2,j}-H_j+1}{a^2}=H_k,
 \qquad (j,k)=(5,8),\ (7,9).
\]
Indeed for spectral roots $\lambda_i=1+a\mu_i$ the numerator
is $\frac12\sum_i(\lambda_i-1)^2$. The common scaling
$q=1+abh$, $s=(1+bc_1)/(1+bc_2)$ and $P_i=1+aB_i$ gives these four
edges by restriction to the two axes, as in the arbitrary-rank
interpolation formula~\eqref{eq:lower-classical-square}.

%% file: sections/spin-limits.tex
\subsection{Bethe equations and their degenerations}
\label{sec:spin-edge-parameters}
Along $2\to5\to8$ the two-site Bethe equations pass from XYZ to XXZ
and then to XXX. Along $2\to4\to7\to9$ we take the Gaudin limit
first and then degenerate the curve. What happens to a Bethe root
when we take these limits?

A root in Figure~\ref{amsframe:spin} belongs to a particular minor.
At ovals 2, 4, 5, 7, 8 and 9 the first minor has degree one. At 3
and 6 clearing the poles of a Baker-Akhiezer wave gives a minor of
degree two. We follow simple roots in the indicated open charts,
with all denominators nonzero and compatible lifts of the periods.
The following calculations explain which quantities can actually be
continued across an arrow.

\paragraph{The two boundaries of the surface.}
Write $\chi_i=e^{2\pi i q_i}$ for the column characters at 1,
$t=e^{2\pi i\eta}$ and $r=P_2^{-1}$. On the smooth surface the first
minor $Q=s_2$ vanishes along a divisor. The retained column vanishes
when $Q(u)=Q(\sigma u)=0$. In rank two its zero scheme on
$A/\langle\sigma\rangle$ is the single marked orbit represented by
$(z_*,\lambda_*)=(2q_2+\eta,r)$ on the regular chart of
Section~\ref{sec:night-boundary}.
On $1\to2$, take $p\to0$ at fixed $w,t$. With $v=\lambda$, the
retained first-row entry tends to $S_2(v)=\theta_w(P_2v)$.
For $S_1(v)=\theta_w(P_1v)$, the limiting wedge in the translated chart is
\[
 W_2(v)=\chi_2 S_1(v)S_2(tv)-\chi_1 S_1(tv)S_2(v).
\]
At $r=P_2^{-1}$ one has $S_2(r)=0$. Evaluating the wedge at
$r$ and $r/t$, then using $\theta_w(t)=-t\theta_w(t^{-1})$, gives
$W_2(r)/W_2(r/t)=t\chi_2/\chi_1$
by \eqref{eq:night-root-limit}. To read the XYZ root, use the inverse
coordinate $x=v^{-1}$. The zero $v=r$ gives $x=P_2$, so the additive
root is
\[
  s=\left[\frac{\log P_2}{2\pi i}\right]=[-y_*]\in\mathcal E_{\tau_\omega},
  \qquad e^{2\pi i y_*}=\lambda_* .
\]
In the two limiting rows the arguments $v,tv$ become $x,t^{-1}x$.
At the root their additive lifts are $s,s+\gamma$, with $\gamma=-\eta$.
The order-two translation $\sigma$ on $A$ determines this step through
the ratio of the two row arguments. The point $\gamma$ on the limiting
elliptic curve can have infinite order. The two
wedge coefficients fix the boundary multiplier. Indeed put
$B(X)=\prod_{j=1}^2\theta_w(X/A_j)$, where the $A_j$ are the inverse
zeros of $W_2$. Choose their lifts so that $A_1A_2=tP_1P_2$,
as required by $W_2(wv)=(tP_1P_2v^2)^{-1}W_2(v)$.
In this product frame
$W_2(1/X)\propto X^{-2}B(X)$. At $X=P_2$ the incidence ratio gives
$q^{-2}B(X)/B(X/q)=q^{-1}\chi_2/\chi_1$, where $q=t^{-1}=e^{2\pi i\gamma}$.
Converting both site factors to odd theta multiplies
$B(X/q)/B(X)$ by $q$. Order the twists $\xi_1,\xi_2$ starting
with the retained second surface column. The XYZ equation then has boundary multiplier
\[
 \frac{\xi_2}{\xi_1}=\frac{\chi_1}{\chi_2}=e^{2\pi i(q_1-q_2)}=\zeta^2
\]
in the determinant-one Bloch framing of \eqref{eq:diamond-ranktwo-ell}
\cite{FVB,KZrank}. It is constant over the dynamical Picard
coordinate $\lambda$.

On $1\to3$ hold $p,t$ fixed and send $w\to0$. Only the indices
$n=0,1$ survive in each theta column. The determinant gives the eRS
spectral curve, with $v$ the reciprocal eigenvalue. On the regular
marked chart the cokernel line $\mathcal M$ and the specified source
line $\mathcal M_0$ determine the two evaluation points by
$\mathcal O(P_1^{\rm BA}+P_2^{\rm BA})
=\mathcal M_0(2P_+)\otimes\mathcal M^{-1}$. Their spectral values
are the $\lambda_i$ of oval~3. The zeros of the cleared first wave
are computed after this Abel inversion
(Section~\ref{sec:night-boundary}).

\paragraph{From XYZ to the two Gaudin equations.}
For $2\to4$ take $\gamma\to0$ at fixed elliptic modulus and
limiting site centers. The site product tends to one at a regular finite root.
Choose the twists so that $\log(\xi_2/\xi_1)=2\gamma c+O(\gamma^2)$
on the branch where the logarithm tends to zero. The figure takes $\xi_2/\xi_1=e^{2\gamma c}$.
Dividing the logarithm by $\gamma$ gives
$-\sum_j\zeta_A(s-a_j)=2c$. Thus the exponent called $c_{\rm G}$
in Section~\ref{sec:oval4} is $-c$.
For $2\to5$ hold $\gamma$ and $\xi_2/\xi_1$ fixed and send $w\to0$. Put
$S=e^{2\pi i s}$, $A_j=e^{2\pi i a_j}$, $q=e^{2\pi i\gamma}$.
The common theta normalization cancels, and each site quotient becomes
\[
 \frac{\sin\pi(s-a_j-\gamma)}{\sin\pi(s-a_j)}
 =q^{-1/2}\frac{S-qA_j}{S-A_j}.
\]
The product over two sites gives
$\prod_j(1-S/A_j)/(1-S/(qA_j))=q\,\xi_1/\xi_2$.
Thus the ordered polynomial twist at~5 is the reciprocal of the XYZ boundary multiplier.
This inversion also reconciles the two diagrams at their common
trigonometric oval. In the surface notation $P_1,P_2$ of
Section~\ref{sec:night-boundary}, the monic polynomial of the
two inverse sites at $w=0$ is
\[
 A(Z)=Z^2-\frac{(\xi_1-t\xi_2)P_1+(t\xi_1-\xi_2)P_2}{\xi_1-\xi_2}\,Z+tP_1P_2 .
\]
Its coefficients follow by expanding the wedge with $S_i(v)=1-P_iv$.
In the surface ordering the particle current has $X=\xi_2/\xi_1$ and
$(y_1,y_2)=(P_1,tP_2)$ in this spectral normalization. Interchanging
the labels sends $(X,P_1,P_2)$ to $(X^{-1},P_2,P_1)$ and preserves
both coefficients. The retained second surface column now comes first,
giving the root $P_2$ and particle position ratio $\xi_1/\xi_2$ in the polynomial chart.

On $4\to7$, $w\to0$ gives
$\zeta_A(s-a_j)\to\pi i(2S/(S-A_j)-1)$.
Substitution in $\sum_j\zeta_A=-2c$ gives
\[
   \frac{\delta_7-1}{S}+\sum_{j=1}^2\frac1{S-A_j}=0,
   \qquad \delta_7=\frac{c}{\pi i}.
\]
Equivalently $\delta_7=-\lim_{q\to1}\log(\xi_1/\xi_2)/\log q$, on the
branches where both logarithms tend to zero. For example, along $2\to4$ in the
particle diagram, $X=\xi_2/\xi_1=1+bd+O(b^2)$ in the surface ordering and
$q=t^{-1}=1-bg$. Hence $\delta_7=-d/g$ in this ordering.
Interchanging the two characters sends $c_2-c_1$ to its negative when
comparing with the lower square. The unit shift in the numerator comes from the
two constant terms in the cotangents.

\paragraph{The two-root Baker-Akhiezer chart.}
For $3\to6$ use the smooth marked chart and the reflected spectral,
evaluation and site coordinates of Section~\ref{sec:limit-3-5}. In
particular $Q_C(v)=Q_R(-v)$ and the roots and both ordered site tuples
change sign. Choose compatible lifts of the roots with
$s_1+s_2=t_1+t_2+u_1$ in $\mathbb C$. This Abel relation is preserved by
the simultaneous reflection. The theta product in the figure has the
same multipliers and divisor as the cleared first minor, so their
quotient is constant. Use this normalization in both frames.

Write $s_b,t_j,z_j$ for the reflected coordinates. At a simple zero
$s_b$ the reflected ratio is
\[
 \frac{Q_C(s_b-\eta)}{Q_C(s_b+\eta)}
 =-\left[1-\eta\frac{Q_C''(s_b)}{Q_C'(s_b)}+O(\eta^2)\right].
\]
The site product is now
$\prod_j \vartheta(s_b-t_j)\vartheta(s_b-\eta-z_j)/
[\vartheta(s_b+\eta-t_j)\vartheta(s_b-z_j)]$.
Its logarithmic increment is
$-\eta\sum_j[\zeta_A(s_b-t_j)+\zeta_A(s_b-z_j)]$.
In the same frame $\log\lambda_i=\eta\gamma_i+O(\eta^2)$, where
$\gamma_i=\lambda_{C,i}/\nu+\zeta_A(u_i^C)$ and the plate writes the
holomorphic coupling as $\nu_{\rm BA}$. Comparing first-order terms
gives
\[
 \sum_j[\zeta_A(s_b-t_j)+\zeta_A(s_b-z_j)]
 =2\zeta_A(s_b-s_{3-b})+\gamma_1-\gamma_2,
\]
using $Q_C''(s_b)/Q_C'(s_b)=2\zeta_A(s_b-s_{3-b})$.

On $3\to5$ and $6\to8$ the raw nodal limit $p\to0$ replaces
$\vartheta$ by $\sin\pi x$ in ratios and $\zeta_A$ by $\pi\cot\pi x$.
It keeps both root factors whenever the zeros remain away from the
node. To read off the single root in the lower oval, take the
fixed-position eigenline to the canonical polynomial chart.
The twists in this chart are $\xi_i=X_i=e^{2\pi i z_i}$. The endpoint matrix
identities in Section~\ref{sec:oval6} give the following exact
prescription. At 5 take $q=t^{-1}$ and the two sites to be the roots
of $\det(vI-L^R_0|_{U=0})$. The root of the first affine oper component
is $s=Y_1$ for $N=2$. At 8 put $d=2\pi i\nu$, let
$C_{ii}=p_i$, $C_{ij}=dX_j/(X_i-X_j)$ for $i\ne j$, and take the
sites to be the roots of $\det(vI-C)$. The shift and first root are
\[
      \epsilon=d,\qquad s=p_1+d\frac{X_1}{X_1-X_2}.
\]
In each case the two-by-two characteristic identity implies the
one-root Bethe equation by evaluation at the root and its backward
translate, as in Sections~\ref{sec:oval5} and~\ref{sec:oval8}.
These arrows determine a new root coordinate on the level. Identifying
the partial Baker-Akhiezer minors with fixed-boundary Baxter operators
across the change of polarization is a further problem. At the top
square, matching the two marked flags likewise requires the eigenline
gluing and the change of polarization described in
Section~\ref{sec:oval1}.

There is a sign check on the ordinary elliptic square. In the nodal
eRS pencil set $\eta=\nu\ell$ and
$Y_i=\exp\{\ell[p_i-\nu\pi\cot\pi(z_i-z_j)]\}$ for $j\ne i$.
With additive spectral coordinate $(v-1)/\ell-d/2$, the $q=t^{-1}$
shift gives step $-d$. The diagonal of the nodal matrix before
subtracting $d/2$ is $1+\ell(p_i+d/2)+O(\ell^2)$, and the product
of its off-diagonal entries divided by $\ell^2$ tends to
$C_{12}C_{21}$. Write $A_p(v)=\det(vI-C(p))$ for the resulting centered polynomial
and $s_-=p_1-d\,\xi_1/(\xi_1-\xi_2)$ for the root obtained from $Y_1$. On this
route $\log q/\ell=-d$. The one-root equation is
$\xi_2 A_p(s_-)=\xi_1 A_p(s_-+d)$. On the fixed-base branch through~6
the momenta are $-p_i$. Since $A_{-p}(v)=A_p(-v)$ in rank two,
the sites, the root and the step all change sign, giving
\[
  s_+^{\rm direct}=-p_1+d\,\frac{\xi_1}{\xi_1-\xi_2}=-s_- ,
  \qquad \xi_2 A_{-p}(s_+^{\rm direct})=\xi_1 A_{-p}(s_+^{\rm direct}-d).
\]
Thus the two paths agree in the reflected additive spectral coordinate.
One can also compare equations at fixed $p$ and fixed sites. In that
comparison $s_+=s_-+2d\,\xi_1/(\xi_1-\xi_2)$ takes
$\xi_2 A_p(s_-)=\xi_1 A_p(s_-+d)$ to $\xi_2 A_p(s_+)=\xi_1 A_p(s_+-d)$,
by expansion of the monic quadratic. Both formulas assume $\xi_1\ne\xi_2$.

\paragraph{The four arrows of the polynomial square.}
Use the two parameters of Section~\ref{sec:lower-square-new}.
At 5 write the multiplicative root and sites as $1+a u$ and
$1+a v_j$, put $\xi_i=1+b c_i$, $q=1+abh$, and fix $h\ne0$.
The XXZ equation becomes the exact identity
\[
 \prod_{j=1}^2\frac{u-v_j}{u-v_j-bh(1+a v_j)}
      =\frac{1+bc_1}{(1+bc_2)(1+abh)} .
\]
On $5\to8$, setting $a=0$ gives the XXX shift $\epsilon=bh$ and
retains the twist $\xi_1/\xi_2=(1+bc_1)/(1+bc_2)$. On $5\to7$, divide the
logarithm by $b$ at $b=0$. With $\Delta=c_2-c_1$ the result is
\[
 (1+a u)\sum_{j=1}^2\frac1{u-v_j}-a+\frac{\Delta}{h}=0 .
\]
In the multiplicative variable $S=1+a u$ this is the equation at
7 with $\delta_7=\Delta/(a h)$. On $7\to9$, letting $a\to0$
in the same display gives $\sum_j(u-v_j)^{-1}+\Delta/h=0$.
On $8\to9$, the first logarithmic derivative in $b$ of the XXX
equation gives the same result, since
$\log(\xi_1/\xi_2)=-b\Delta+O(b^2)$. Hence both paths give the same additive
sites, the same root coordinate and $\delta_9=\Delta/h$.

%% file: sections/rep-guide.tex
\subsection{Double affine Hecke algebras and particle representations}
\label{rep:guide}

Figure~\ref{fig:daha-diamond} displays the spherical current at the
apex, its two elliptic limits and the mixed relations at the lower ovals. Table~\ref{tab:particle-reps} specifies
the modules on which the Hamiltonians act.
A spin representation determines which Bethe equations to impose.
A representation of the particle algebra determines which functions
the quantized Hamiltonians act on. It is useful to keep the two
constructions separate even at the center of the diamond. For finite-dimensional
site modules the XXZ transfer matrix acts on a finite-dimensional
weight space. The Macdonald operators act on symmetric Laurent polynomials of unbounded
degree. The equivariant weights that specify the sites in the flag
example also enter the particle spectrum. A geometric bridge between
them is furnished by the vertex of the cotangent bundle of the flag
variety (Section~\ref{sec:quantum-5}).

The particle representation answers a question that the joint spectrum
alone leaves open. Knowing the eigenvalues of all Macdonald operators
on $P_\mu$ determines the values of the elementary symmetric functions
at $V_i=t^{N-i}Q^{\mu_i}$. To reconstruct multiplication by
$x_1+\cdots+x_N$ in that basis one also needs the matrix entries
between neighboring weights. The Pieri rule supplies them.
For example, in the elliptic deformation at oval~2 the two-particle
raising operator, in monic normalization, acts by
\[
 \frac{\rho_2(x^+_0)}{a^+}P_{(a,b)}
   =P_{(a+1,b)}
    +\frac{\theta(tv)\theta(Qv/t)}{\theta(v)\theta(Qv)}
     P_{(a,b+1)},\qquad
 v=t^{-1}Q^{b-a},\qquad a\ge b .
\]
The root mode $x_0^+$ and its scalar $a^+$ are given in
Section~\ref{rep:2}. Here $\theta$ is the multiplicative theta function with parameter
$\omega$. The second term is omitted at $a=b$, where its numerator
vanishes. At $\omega=0$ the operator becomes multiplication by $x_1+x_2$.
For generic $\omega$ ordinary multiplication already produces an
extra term at $(a,b)=(3,0)$ (Section~\ref{rep:bietrans}). It is the
determinant ratio in Proposition~\ref{rp:edim:prop:root} that
preserves the two allowed moves. Thus the root action retains the
allowed moves of the Macdonald rule while deforming their coefficients.

\begin{table}[htbp]
\centering\small
\caption{Particle actions in the nine ovals. The last column links to
the corresponding constructions.}
\label{tab:particle-reps}
\begin{tabularx}{\linewidth}{@{}c >{\raggedright\arraybackslash}p{.30\linewidth} >{\raggedright\arraybackslash}X r@{}}
\toprule
Oval & Algebra or generators & Module and Hamiltonians & Section \\
\midrule
1 & Spherical DAHA and elliptic Hall algebra
  & In the elliptic Pieri basis the normalized current is spherical. Ordered minors give one Hall algebra element per coefficient for all ranks. & \shortstack[r]{\ref{sec:dell-bernstein}\\\ref{dbr:hall}}\\ \addlinespace
2 & DAHA in the dual elliptic basis
  & On Laurent polynomials the transported Bernstein family gives the normalized dual Ruijsenaars current. The toroidal root action differs from transported multiplication. & \shortstack[r]{\ref{sec:daha-dual-ers}\\\ref{rep:2}}\\ \addlinespace
3 & Elliptic Ruijsenaars shifts
  & Symmetric Laurent polynomials completed in $p$ carry the spherical action. Over the generic formal field a spherical vector with the vacuum character generates all $N!$ ordered weights. & \shortstack[r]{\ref{sec:daha-ers}\\\ref{rep:finite-kernel}}\\ \addlinespace
4 & Transported graded Cherednik algebra
  & Interlacing acts on filtered polynomials. The normalized dual Calogero-Moser Hamiltonians generate their spherical centralizer with the determinant inverted. & \shortstack[r]{\ref{rep:4}\\\ref{sec:dual-cm-daha-centralizer}}\\ \addlinespace
5 & Type-$A$ DAHA
  & The polynomial representation on Laurent polynomials restricts to the Macdonald operators. The two Bernstein families exchange under duality. & \ref{low:5}\\ \addlinespace
6 & Elliptic Dunkl operators
  & The quadratic integral on meromorphic germs has elliptic pair potential. Position periods act on reflected germs with shifts of the scalar spectral labels. & \shortstack[r]{\ref{rep:6}\\\ref{sec:cm-ordered-periods}}\\ \addlinespace
7 & Degenerate DAHA in additive coordinates
  & For regular Dunkl multiplicity the ordered translations $U_i$ give an $N!$-dimensional joint eigenspace of the $e_r(U)$ at the constant character. Its invariant part is a line. & \ref{low:7}\\ \addlinespace
8 & Trigonometric Cherednik algebra
  & Differential-reflection operators on Laurent polynomials give the trigonometric Calogero-Moser integrals and the differential equations for the kernel shared with oval~7. & \ref{low:8}\\ \addlinespace
9 & Rational Cherednik algebra
  & The two degenerations agree on the polynomial module. The invariant pairing determines the joint symmetric Dunkl kernel. & \ref{low:9}\\
\bottomrule
\end{tabularx}
\end{table}

\subsubsection{The four rational and trigonometric ovals}
In Cherednik's polynomial representation we can act on ordered
variables first and take symmetric functions afterward
\cite{LowCheDunkl,LowCheKZ,LowCheMac,LowCheNS,LowCheBook}.
The finite Hecke symmetrizer $e$ projects onto the symmetric
subspace. If $H$ is the full algebra, $eHe$ is called its spherical
subalgebra. It contains both multiplication by symmetric functions
of position and the commuting particle operators. This explains
why a symmetry of the algebra can relate two eigenvalue problems.
In the two degenerations $5\to7$ and $5\to8$ one of the two
multiplicative families becomes additive. Keeping the order of
the generators gives the same graded algebra in two polarizations.
For its spherical part Proposition~\ref{low:kernel} proves
\[
 \rho_7(A)_x\Phi(x,y)=\rho_8(\iota(A))_y\Phi(x,y).
\]
The kernel here is the Heckman-Opdam function. Applying this equality
twice explains the reversal of products in $\iota$. Taking the
second additive limit in either order gives the rational Cherednik
algebra and its spherical Calogero-Moser operator
\cite{LowEG,QLowDunkl}. We give the shifts, coupling signs and
scalar gauges in Sections~\ref{low:5}, \ref{low:7}, \ref{low:8}
and~\ref{low:9}. The comparison also works before taking a limit.
A filtered change of polynomial basis at oval~7 intertwines the
normalized differences with rational Dunkl operators. Applying it
to each Taylor coefficient at oval~8 expresses the Heckman-Opdam
kernel in terms of the symmetric Dunkl kernel of oval~9
(see~\eqref{low:8-taylor-eq}). The same change of basis identifies
the ordered eigenspace of the elementary symmetric functions of the
translations with the rational Dunkl harmonics. The pairing with the
coinvariant algebra explains both its dimension and its unique invariant
line (Corollary~\ref{low:7-harmonics}).

\subsubsection{Two meanings of an elliptic action}
The residue construction of Ginzburg, Kapranov and Vasserot
\cite{RepGKV} and the sheaf algebras of Rains \cite{RepR}
ask which local difference-reflection operators glue over an
elliptic base. This is a question about poles and line bundles.
A second construction starts with currents and deforms their
relations in a formal parameter
\cite{RepDI,RepMi,RepFJMM,RepKO}. At fixed rank a closed operator
image of the latter can be calculated on the multiplicative
cover. Passing from that image to a sheaf on the elliptic curve
requires keeping track of changes of lift.

The distinction is visible in the two boundaries of the
double-elliptic current. We compare separate copies of the system,
identifying the surviving momentum parameter of oval~2 with the
surviving position parameter of oval~3. Write $\omega$ for their
common value in this comparison. Up to a factor independent of
the state, the theta section on a weight $\mu$ is
\[
 d_\mu(z)=\prod_{i=1}^N\Theta_\omega(zt^{N-i}Q^{\mu_i}).
\]
The Cartan action giving the eigenvalue is $d_\mu(z)/[z^0]d_\mu(z)$,
where $[z^0]$ selects the constant Laurent coefficient.
A ratio of four translates gives the Drinfeld current
\eqref{rp:edim:eq:drinfeld}. The elementary Hecke correspondence
on the multiple curve yields the coefficients of both root
currents. Evaluation exchanges these moves with ordinary particle
shifts (Theorems~\ref{rep:pairing} and~\ref{rp:sheaves:modules}).
One can then ask whether a rotation of the two gradings carries
the distinguished commuting families to one another.

At fixed elliptic parameter the ordered representations admit
a description in terms of the divisor of the $N$ row positions.
For independently varying anchors the values of the Cartan current
generate all symmetric functions with poles allowed only at fixed
points of the individual curves. The exchange relations replace
one point $x$ by $Qx$ or $Q^{-1}x$. Even when the points coincide,
the two-sided ideal of all additional relations at rank $N$ is
generated by the Cartan equations alone
(Theorem~\ref{rep:fixed-kernel}). For example, in two particles
three generic Cartan values satisfy an equation of degree four in
each variable (Proposition~\ref{rep:fixed-degree}).
When two divisors are added, a move of a point of one divisor
tests the Cartan current of the other. Allowing poles along
translated diagonals between them gives a coassociative
meromorphic coproduct (Theorem~\ref{rep:co-main}).

On the completed modes at level $(0,0)$ the Miki rotation changes
the coproduct by an explicit twist (Theorem~\ref{rep:co-miki}).
The ordinary elliptic
Ruijsenaars family involves a further correction computed in
Section~\ref{rep:correction}. For meromorphic operators one
auxiliary coordinate compensates the change of line in both
parameter directions. The exchange on two modules has order four,
but its square, charge conjugation, has no automorphism square root
in the algebra of finite words of Section~\ref{rep:meromorphic}.
In the formal extension of Section~\ref{rep:framing} the second
grading is the weight of scalar changes of the framing of a sheaf.
The Picard stack of $\mathbb P^1$ records this weight together with
the degree. Its pairing explains why the rotation takes $(n,j)$ to
$(-j,n)$ (Section~\ref{rep:framing-sheaves}).

\subsubsection{The two Calogero-Moser actions and their common kernel}
A direct comparison with the boundary algebras is possible before
taking the additive limit. The first elliptic correction at ovals~2
and~4 has a shift whose coefficient must vanish on a particular
divisor in the undeformed representation. Its actual coefficient
is generically nonzero (Proposition~\ref{rep:wall}). The interlacing
measure gives an explicit change of representation $W_N$ at oval~4.
It preserves the degree filtration and transports the whole
spherical graded Cherednik algebra, including the normalized
Hamiltonians (Theorem~\ref{rep:46-action}).

What replaces multiplication by the elementary symmetric functions
of the additive coordinates? We take the additive limits of the
same omitted columns that give the elliptic Ruijsenaars roots.
After a common conjugation their action on the kernel is
\[
 \overline B_r\Psi_{N,\omega}=\mathsf I_r(\omega)\Psi_{N,\omega},
 \qquad 1\le r\le N .
\]
Here $\mathsf I_r$ is an ordinary elliptic Calogero-Moser integral
in the spectral labels. This is an equality of two operator actions
on the kernel. Replacing the corrected quadratic expression by
ordinary multiplication introduces a derivative in the elliptic
parameter, as in~\eqref{rep:46-heat}. The two formal actions are
opposite. As $N$ varies they realize the stable spherical algebra
of Schiffmann and Vasserot \cite{Oval7SV}
(Theorem~\ref{rep:46-transfer} and Corollary~\ref{rep:46-stable}).
The Laurent multipliers in this statement live on the multiplicative
cover. The coefficients of the theta product give homogeneous
coordinates for a divisor with fixed product. Changing one lift
sends $H_j$ to $H_1^{-1}H_{j+1}$, while the corrected coordinates
are global. We construct the ordered dual sheaf, identify its
opposite with the critical Cherednik sheaf, and derive both
period changes on the equations (Section~\ref{rep:46-global}).
In the separate factorization of the unnormalized pencil the
individual Grekov-Zotov modes scale both parameters. They require
the larger algebra of divided differences and bare translations
(Theorem~\ref{rep:46-nil}). Its coproduct records which particles
belong to each block and commutes with the simultaneous dilation
of the blocks. Adding effective divisors gives the spectral
coproduct. Its expansion gives a coproduct on the stable
spherical algebra (Theorem~\ref{rep:cm-stable-cop}). The ordered
actions agree after a change of basis constructed
from one Harish-Chandra branch of the kernel at ovals~7 and~8
(Sections~\ref{rep:cm-blocks}, \ref{rep:cm-factor}
and~\ref{rep:cm-chamber}). The neighboring chambers are related by
Hecke braid matrices. The second elliptic period shifts one
label and gives the affine generator. The comparison with
Felder's matrix requires an additional spectral difference
(Sections~\ref{rep:cm-walls} and~\ref{rep:cm-affine}).
We obtain this difference from two marked restrictions of
the Poincar\'e line and construct the exchange for ordered
blocks. In the stable spherical algebra the opposite expansions
of the interaction differ by a distribution on the collision
divisor (Section~\ref{rep:cm-universal}). We give the exchange
a universal realization on an enlarged algebra using dynamical
color spaces, translations of the order of the blocks and
Taylor data at collisions (Section~\ref{rep:cm-hopf}).
The antipode detects information lost on the disjoint locus.
The smaller construction of Section~\ref{rep:cm-strata} uses
the formal neighborhoods of the collision strata. To split
a divisor one retains the coincidences across the two blocks.

Two orderings have to be kept apart in the integral transform.
Reflections act on the particle variables. The marks act on the
orderings of the spectral divisor. When two labels coincide, the
two orderings retain a value and a derivative. In arbitrary rank
we use the full finite scheme of orderings and compare the resulting
integral with the Poincar\'e pairing (Section~\ref{rep:46-transform-global}).
The ordered integral acts on finite jets at each order in $\omega$.
The jet order may grow with the order in $\omega$. An integral
translation prevents completion in unrestricted Taylor degree
(Theorem~\ref{rep:46-jet-integral} and Section~\ref{rep:46-jet-completion}).
For $N\ge2$ and generic marks, a choice of $N!$ generically
independent degree-$N$ products on an Abel fiber has a determinant
divisor of degree $N\,N!/2$
(Proposition~\ref{rep:46-frame-divisor}). The relative direct image
of the Poincar\'e kernel is supported on the position diagonal.
Theorem~\ref{thm:cm-ordered-periods} computes both position periods
on reflected germs. Passing from the initial-value normalization
to the period normalization changes the auxiliary basis
by~\eqref{eq:cm-turn-normalization}. The scalar part acquires a
change of label on the second period. The complementary part keeps the original labels.
Proposition~\ref{prop:cm-period-exchange} gives the corresponding rule
for the marked exchanges. For a fixed regular position germ the
finite ordered products of the currents converge locally uniformly
in the lifted labels (Proposition~\ref{prop:cm-period-sum}). This
estimate gives no uniform control over the dilated positions $mx$.
Descent with fixed boundary conditions is a further global problem.

\subsubsection{The spherical double-elliptic current}
At fixed $N$ the power sums of the Cherednik operators measure the
change of a Macdonald eigenvalue along a Pieri strip. Their
commutators with multiplication by elementary symmetric functions
therefore pick out the rows on which the strip adds a box. This
recovers the elliptic strip coefficients in the completed spherical
DAHA (Theorem~\ref{thm:dell-spherical-current}). Using strips in
both directions gives an expression independent of $N$ in the
elliptic Hall algebra (Theorem~\ref{thm:dell-hall-current}).
The left normalization is essential. The two limits give the
polynomial representation at oval~2 and the elliptic difference
operators at oval~3.

The symmetric operators require no ordering of the particles.
For the comparison with ordered modules we give two additional
constructions. The theta flag factors the determinant into
reflection operators (Theorem~\ref{thm:dell-theta-rows}), while a
choice of coinvariant basis lifts the elementary symmetric
coefficients to commuting operators (Section~\ref{dbr:section}).

The choice of a space of sections poses a separate problem.
For fixed $p\ne0$, finite support in the multipliers at each order
excludes scalar eigenvectors, while an unrestricted labeled orbit
admits $N!$ free initial sections for every tuple of relative energies
(Section~\ref{rep:1-orbits}). The Laumon wave uses a prescribed
chamber and leading character.

%% file: sections/oval-1-double-elliptic.tex
\section[The double-elliptic system]{Surface opers and the double-elliptic system}
\label{sec:oval1}
The top Wronskian of the surface oper describes the centered DELL
levels as Lagrangian fibers on the regular chart. The marked minors
give their separated coordinates. We first establish this geometric
description and then turn to the quantized current and its formal joint
eigenfunction in the full-flag chamber.

\subsection{Double-elliptic duality and the characteristic current}
In the two-body problem one can choose a dual coordinate $Q$ so that
the original Hamiltonian becomes the free energy $h_0(Q)$. Expressing
the free energy of the original position in the new canonical pair
then gives the dual Hamiltonian. In 1999 Braden, Marshakov, Mironov
and Morozov used this construction to obtain a
family with elliptic dependence on both the relative position and its
conjugate momentum \cite{DualCMBMMM}. The self-duality in this construction
concerns one relative degree of freedom \cite{QUpMM}. The momentum modulus varies with
the position and the coupling. Braden, Gorsky, Odesskii and Rubtsov
gave an algebraic realization of the two-body dynamics
\cite{IntroBGOR}. An Abelian surface entered the many-particle problem
through a different construction. Braden and Hollowood placed the
Seiberg-Witten curve of a torus-compactified six-dimensional gauge
theory inside such a surface \cite{HistBH}. Aminov, Braden, Mironov,
Morozov and Zotov studied theta Hamiltonians on the Jacobian of the
Seiberg-Witten curve. Poisson commutativity imposes identities on the
theta constants of its period matrix. They derived these conditions for
$N$ particles and proved the theta identities for three particles
\cite{DELLSWTheta}.

In 2019 Shakirov and the author proposed quantum many-particle Hamiltonians
as normalized modes of a current, which we call the KS current \cite{KS}. One elliptic parameter enters the
theta functions of the particle positions. The other weights the momentum shifts.
The two independent limits exhibited in that paper consequently reach
different Ruijsenaars problems. Grekov and Zotov expressed the quantum
generating function as a ratio of normally ordered determinants. Its
classical limit gives the characteristic determinant used below \cite{GZ}.
Mironov, Morozov and Zenkevich compared the eigenfunctions of the
dual elliptic Ruijsenaars system with those of the degenerate
KS operators. The two families of symmetric functions
are dual for the Schur scalar product \cite{QUpMMZ}. Mironov and Morozov
constructed examples of the dual Ruijsenaars Hamiltonians and explained
why extending position-momentum self-duality to the full many-particle
system remains a separate problem \cite{QUpMM}. Zenkevich recovered the
ordinary elliptic Ruijsenaars operators and the trigonometric limit of
the KS operators from two specializations of quantum
toroidal intertwiners \cite{DELLSpiral}.

The wavefunctions have a geometric counterpart in the affine Laumon
spaces. Shiraishi related his non-stationary Ruijsenaars series to their
equivariant Euler characteristics \cite{QEllShiraishi}. Awata, Kanno,
Mironov and Morozov introduced a second elliptic parameter into this
series and computed the generating function of the equivariant elliptic
genera. They proposed the elliptic lift as a wavefunction for a
non-stationary double-elliptic equation \cite{LaumonELS}. Mironov,
Morozov, Popolitov and Zakirova studied two specializations of this same
series. Specializing the spectral parameters at a partition gives
symmetric polynomial coefficients, while specializing the coupling gives
coefficients of Baker-Akhiezer type \cite{DELLTriads}.

At the level of equivariant $K$-theory, Awata, Hasegawa, Kanno, Ohkawa,
Shakirov, Shiraishi and Yamada proved that the rank-two affine Laumon
partition function solves Shakirov's non-stationary difference
equation. At suitable masses the equation reduces to the quantum
Knizhnik-Zamolodchikov equation, and they identify the partition
function with a Jackson integral solution \cite{QEllAH2}. In higher rank the authors
constructed the difference operator and identified its mass
specializations with $R$-matrices on symmetric tensor representations.
They conjecture the affine Laumon partition function as its solution
\cite{QEllAH3}. The stationary eigenvalue problem for the current
with both elliptic parameters is stated in Section~\ref{sec:quantum-1}.

\par\smallskip\noindent\textbf{Summary of the results.}
We prove classical Liouville integrability of the centered DELL system
on the regular particle chart. For $N>2$ the Kummer argument assumes
that the dual linear system contains a smooth irreducible curve.
The top Wronskian of the cyclic flag is
the evaluation determinant on the dual Abelian surface. Its coefficients
give the classical DELL current of \cite{GZ,KS}.

The proper Wronskians depend on the ordered columns and the initial
row. Their divisorial orders give the regular-singularity data of
the marked flag (Theorem~\ref{thm:dell-divisorial-formula}).
On the finite chart with distinct flat characteristics, the maximal
minors of columns $2,\ldots,N$ cut out a scheme of length $N-1$.
Vanishing there is necessary and sufficient to complete the determinant
by a column in its prescribed line (Proposition~\ref{prop:surface-finite-completion}).
For every $N\ge2$, Theorem~\ref{thm:dell-retained-darboux} identifies
the particle symplectic form in the coordinates of this scheme.
On the reduced regular chart its ordered points give the separated
canonical pairs $(z_i,\lambda_i^{-1})$. Requiring the support curve
to contain them determines the Hamiltonian ratios where $O_0\ne0$
(Corollary~\ref{cor:dell-minor-separation}). A microscopic lattice
model for these Bethe equations remains to be constructed.

A parabolic modification reconstructs the surface map up to scalar.
Its projection to the omitted flat quotient recovers the retained
ideal scheme-theoretically (Theorems~\ref{par:recon}
and~\ref{par:minor}). Forgetting the ordering gives a Hilbert scheme
chart whose centered Poisson bracket extends across particle
collisions (Theorems~\ref{par:Hilb} and~\ref{par:poisson}).
In Picard rank one the inverse for the retained scheme is a finite
\'etale cover of degree $N^2$ before one orders its points.
The possible completions at a collision are described separately
(Theorems~\ref{par:etale} and~\ref{par:completion}).
We follow the modification through both Ruijsenaars limits in
Sections~\ref{par:hom3} and~\ref{par:hom2}.

Theorem~\ref{thm:dell-full-quantum} proves that the left-normalized
quantum Hamiltonians commute in every rank at generic independent
shift $Q$ and coupling $t$, coefficientwise in $\omega$ and
meromorphically in $p$ for $0<|p|<1$, with a regular-position limit
at $p=0$. For generic framing the normalized stationary affine Laumon
elliptic genus is their unique joint wave in the full-flag cyclic
chamber with the prescribed leading character and relative
position-constant term one, to all orders in both elliptic parameters
(Theorem~\ref{thm:dell-all-rank-laumon}). At $t=Q$ conjugation to
commuting translations gives the wave explicitly
(Theorem~\ref{thm:dell-quantum-equal-shift} and
Proposition~\ref{prop:dell-equal-shift-laumon}).
Section~\ref{rep:1} realizes the particle action on a family of flat
lines. It gives the changes of multiplier under each lattice shift
and the multiplication law before symmetrization. For $N\ge2$, fixed $0<|p|<1$ and generic $Q,t$ with $t$ of infinite multiplicative order,
finite multiplier support at each order excludes a nonzero scalar
eigenvector of $H_1$. On an unrestricted labeled orbit at fixed
integer homogeneity every tuple of relative energies admits $N!$
arbitrary meromorphic initial sections
(Proposition~\ref{rep:1-support} and Theorem~\ref{rep:1-initial}).
This explains why the chamber condition matters.

In the elliptic Pieri basis we realize the left-normalized current
in the completed spherical DAHA (Theorem~\ref{thm:dell-spherical-current}).
We then express it in the elliptic Hall algebra by a sum over
partitions. The same expression acts in every rank, and its two
elliptic limits give the dual and ordinary Ruijsenaars operators
(Theorem~\ref{thm:dell-hall-current}). For each coefficient we give a
sufficient particle number to test equality in the corresponding
filtered piece. The uniform bound for the filtration is sharp
(Lemma~\ref{rp:miki:sep}). Two transported position sums
and the two modes $H_1,H_{N-1}H_N^{-1}$ topologically generate the
spherical algebra in this realization (Corollary~\ref{dbr:four}).
For ordered particles we
also factor the determinant into elliptic reflection rows and
compute the change of ordering of the full rows
(Theorem~\ref{thm:dell-theta-rows} and~\eqref{drow:exchange}).
The marked pencil gives a separate position realization at fixed
$p$ and formal $\omega$. Its mixed products extend through position
collisions by cancellation of paired residues
(Proposition~\ref{dpos:mark}).

\subsection{Cyclic difference opers on the Abelian surface}
\label{sec:diamond-dell}
The oper lives on an Abelian surface $A$ with a translation $\sigma$ of
order $N$. This translation generates the deck group of the cover
$A\to X=A/\langle\sigma\rangle$. Each particle determines a flat line
bundle on $A$, and their direct sum is a rank-$N$ bundle equivariant
under this cyclic deck group. The lift of $\sigma$ transports fibers
around each orbit and returns to the
identity after $N$ steps. It preserves the Miura flag given by the
ordered summands. To obtain the oper flag, choose a covector with values
in the principal theta line and mark it as the first row. Evaluate it
at each point of the orbit and pull the rows back to the initial fiber.
Where the rows are independent, their successive common kernels form a
complete flag, and one step of transport induces isomorphisms between
successive graded lines. The choice of first row marks the flag on $A$.
At base points the graph closure of the flags and their translates
carries the limiting subbundle flags. The determinant of all $N$ rows
is the top Wronskian, which descends as a theta section on $X$ and cuts out
the DELL spectral curve.

Fix the rank $N\ge2$, ordered additive particle positions $q_a\in\mathbb C$
and multiplicative momenta $P_a\in\mathbb C^\times$, $1\le a\le N$.
Take $\sum_a q_a=0$ and $\prod_aP_a=1$. The elliptic moduli are
$\tau,\tau_\omega$ and the coupling is $\eta$. Write
$p=e^{2\pi i\tau}$, $\omega=e^{2\pi i\tau_\omega}$ and
$t=e^{2\pi i\eta}$. The half-period parameter $x=e^{\pi i\tau}$ used
in the degeneration below is denoted by $p$ in Figure~\ref{amsframe:diamond}.
The parameter $p$ of this section is its square. With additive coordinates $u=(z,y)$ on
$\mathbb C^2$, define
\[
 \Omega=\begin{pmatrix}N\tau&-N\eta\\-N\eta&\tau_\omega\end{pmatrix},
 \qquad A=\mathbb C^2/(\mathbb Z^2+\Omega\mathbb Z^2),\qquad
 \sigma(z,y)=(z-\tau,y+\eta).
\]
The symmetry of $\Omega$ and the condition $\operatorname{Im}\Omega>0$
give $A$ its principal polarization. In the lattice basis
$e_1,e_2,\Omega e_1,\Omega e_2$, its integral alternating form pairs
$e_i$ with $\Omega e_j$ by $\delta_{ij}$. The real-period and
$\Omega$-period sublattices are each isotropic. A principal theta line $\mathcal M_A$ has
one section up to scale. The period $\Omega e_1=(N\tau,-N\eta)$
translates both spectral coordinates. Taking one $N$th of this
period with the opposite sign gives the oper step $\sigma$.
Its exact order is $N$, since $k\Omega e_1/N$ belongs to the period
lattice precisely when $N$ divides $k$. Thus one spectral orbit
supplies the $N$ rows of the Wronskian.

\par\smallskip\noindent\textbf{The spectral surface and its polarization.}
Passing to $X=A/\langle\sigma\rangle$ adjoins $(\tau,-\eta)$ to the
period lattice. In coordinates $(z,y)$ the four generators of $X$ are
\begin{equation}\label{eq:dell-spectral-lattice}
 (1,0),\qquad (0,1),\qquad (\tau,-\eta),\qquad (-N\eta,\tau_\omega).
\end{equation}
At $\eta=0$ this gives
$X=\mathcal E_\tau\times\mathcal E_{\tau_\omega}$, where
$\mathcal E_\alpha=\mathbb C/(\mathbb Z+\alpha\mathbb Z)$.
The corresponding oper cover is
$A=\mathcal E_{N\tau}\times\mathcal E_{\tau_\omega}$. At nonzero
coupling, going around the $\tau$-period changes $y$ by $-\eta$,
and going around the $\tau_\omega$-period changes $z$ by $-N\eta$.
The holomorphic form $dz\wedge dy$ descends through all four
translations.

Write $\pi:A\to X$ for this degree-$N$ isogeny. The orbit rows take
values in the translates of $\mathcal M_A$. Hence the top Wronskian
in the centered frame takes values in $L=\det(\pi_*\mathcal M_A)$.
Indeed $\pi^*\pi_*\mathcal M_A$ is the direct sum of the $N$
translates, giving $\pi^*c_1(L)=N c_1(\mathcal M_A)$. For this class
the pairing of $e_1$ with $\Omega e_1/N$ is $1$, and that of $e_2$
with $\Omega e_2$ is $N$. These are the elementary divisors of $L$
on the lattice \eqref{eq:dell-spectral-lattice}. Thus $c_1(L)^2=2N$, and Riemann-Roch gives
$h^0(X,L)=N$. The top Wronskian specifies a curve in
$|L|\simeq\mathbb P^{N-1}$. Since $K_X$ is trivial, adjunction gives
$2g(C)-2=2N$ for a smooth connected member $C$. For $N=2$ the two
theta sections therefore give a pencil of genus-three curves.

\par\smallskip\noindent\textbf{The Braden-Hollowood surface.}
In the compactified six-dimensional gauge theory, Braden and Hollowood
place the Seiberg-Witten curve on a $(1,N)$-polarized Abelian surface
$Q$. A circuit of one torus shifts the coordinate on the other by
the adjoint mass $m$. To compare their conventions with
\eqref{eq:dell-spectral-lattice}, use
$(z_1,z_2)=(z,Ny)$. The period matrix of $X$ in these coordinates is
\[
  \left(\begin{array}{cc|cc}
       1&0&\tau&-N\eta\\
       0&N&-N\eta&N\tau_\omega
  \end{array}\right).
\]
Writing $x_{\rm BH}$ for their physical coordinate, their normalization
is $z_2=N\beta x_{\rm BH}/(2\pi i)$. Thus $y=\beta x_{\rm BH}/(2\pi i)$,
$\rho=\tau_\omega$, and the signed mass
parameter in our convention is $\beta m/(2\pi i)=-\eta$
\cite[\S2, (2.12)--(2.19)]{HistBH}. This identifies the period lattice
in the Braden-Hollowood presentation. With the quantum momentum
parameter fixed at $w=\omega=e^{2\pi i\tau_\omega}$, the auxiliary
classical theta matrix in \cite[(2.3)--(2.4), \S4.1, version 3]{KS}
uses $e^{2\pi i\tau_2}=w^2$. The comparison of current coefficients
below does not require identifying these two period matrices.
Braden and Hollowood present the curve as the
zero of a linear combination of $N$ surface theta functions. Aminov,
Braden, Mironov, Morozov and Zotov express its coefficients using
theta functions of the $N-1$ relative Jacobian variables
\cite[\S2, (2.4)--(2.5)]{DELLSWTheta}. In our particle coordinates
the Fourier expansion of the top Wronskian gives those projective
curve coordinates in the basis $F_k$ as $[O_0:\cdots:O_{N-1}]$
by \eqref{eq:dell-support-fourier}.

The same period data also specify the surface carrying an individual
particle. Put $D=\operatorname{diag}(N,1)$. The inclusions of period
lattices give two degree-$N$ isogenies
\[
 S=\mathbb C^2/(D\mathbb Z^2+\Omega\mathbb Z^2)
       \longrightarrow A \xrightarrow{\ \pi\ } X .
\]
A particle gives the point $(-Nq_a,(2\pi i)^{-1}\log P_a)$ of $S$.
The composite identifies $X$ with $\widehat S=\operatorname{Pic}^0(S)$
via the polarization of $S$. Section~\ref{sec:dell-support-fibration}
uses this identification to evaluate a theta basis at translated
particle points. On the intermediate surface $A$, the cyclic
translation gives the finite-orbit version of the flag and transversality conditions
of \cite[Definitions 2.1--2.4]{Zoo}.

\begin{definition}\label{def:dell-surface-oper}
A \emph{cyclic surface difference oper} on $(A,\sigma)$ consists of a rank-$N$ holomorphic bundle $E$ on $A$, an
isomorphism $\Phi:E\to\sigma^*E$, and a complete flag of subbundles
$0=\mathcal L_0\subset\mathcal L_1\subset\cdots\subset\mathcal L_N=E$
on a dense $\sigma$-invariant open set. The fiber map of $\Phi$ is
$\Phi_u:E_u\to E_{\sigma u}$. Its iterates are
$\Phi^{[j]}_u=\Phi_{\sigma^{j-1}u}\cdots\Phi_u$ for $j\ge1$, with
$\Phi^{[0]}=1$. We require $\Phi^{[N]}=1$. Put
$G_i=\mathcal L_i/\mathcal L_{i-1}$ with $\operatorname{rk}\mathcal L_i=i$.
For $1\le i<N$ the oper conditions are
\[
 \Phi(\mathcal L_i)\subset\sigma^*\mathcal L_{i+1},
 \qquad \beta_i:G_i\xrightarrow{\ \sim\ }\sigma^*G_{i+1},
\]
where $\beta_i$ is induced by $\Phi$. An isomorphism of opers is a
bundle isomorphism intertwining $\Phi$ and carrying one oper flag to
the other on the common regular locus. In determinant one we also
fix a $\Phi$-invariant trivialization of $\det E$.
\end{definition}

\begin{definition}\label{def:dell-miura}
A \emph{Miura cyclic surface oper} carries a second complete flag
$F^{\rm M}_\bullet$ with
$\Phi(F^{\rm M}_i)=\sigma^*F^{\rm M}_i$. A \emph{split twist} fixes
an ordered family of flat lines $F_a$ on $A$, each with a lift
$\phi_a:F_a\to\sigma^*F_a$ whose $N$th iterate is the identity.
In the split twisted Miura structure we identify
$(E,\Phi)$ with $\bigoplus_a(F_a,\phi_a)$ and take
$F^{\rm M}_i=\bigoplus_{a=N-i+1}^N F_a$. The isomorphisms preserve
the ordered summands and their lifts. In a changed frame the lift
matrix is $g(\sigma u)\Phi_u g(u)^{-1}$.
\end{definition}

For the DELL twist, the multiplier of $F_a$ along $\Omega m$,
$m=(m_1,m_2)\in\mathbb Z^2$, is $e^{-2\pi i N m_1q_a}P_a^{m_2}$.
Its multipliers along $\mathbb Z^2$ are one. In these frames the
lift is the constant $\xi_a=e^{2\pi i q_a}$. Indeed $\xi_a^N$
equals the multiplier along $-\Omega e_1$, the displacement of
a full orbit on the universal cover. The two center conditions
trivialize $\det E$ with its lift.

\begin{definition}\label{def:dell-theta-marking}
Let $\mathcal M_A$ be the principal theta line on $A$ with the
characteristic specified below. A \emph{theta marking} of the split
bundle is a covector $s:E\to\mathcal M_A$ whose $N$ orbit rows are
generically independent, with the initial row and column order fixed.
The $a$th component is a section of $\mathcal M_A\otimes F_a^{-1}$.
Set
\begin{equation}\label{eq:surface-graded-flag}
 s^{(j)}(u)=s(\sigma^j u)\circ\Phi^{[j]}_u:
 E_u\longrightarrow(\mathcal M_A)_{\sigma^j u},\qquad
 \mathcal L_{N-k}=\bigcap_{j=0}^{k-1}\ker s^{(j)},\quad 1\le k\le N .
\end{equation}
We call $s^{(0)}\wedge\cdots\wedge s^{(N-1)}$ the \emph{top Wronskian}.
In local frames it is the determinant of the orbit matrix.
\end{definition}

\begin{proposition}\label{prop:dell-orbit-flag}
On the nonvanishing locus of the top Wronskian the kernels
in \eqref{eq:surface-graded-flag} and the ordered flat summands define
a split twisted Miura cyclic surface oper.
\end{proposition}
\begin{proof}
Pulling a covector at $\sigma u$ back by $\Phi_u$ sends the $j$th
row there to the $(j+1)$st at $u$. After $N$ steps the initial row
returns. Thus translating the initial point permutes the full orbit
cyclically, and linear independence holds on a $\sigma$-invariant
open set. The first $k$ rows there have a kernel of rank $N-k$.
If $v$ is in that kernel, $\Phi_uv$ is killed by the first $k-1$
rows at $\sigma u$. It is also killed by the next row precisely
when $s^{(k)}(u)v=0$. Hence the map on the two successive line
quotients is injective, and so is an isomorphism on each fiber.
The split lift preserves the second flag. Rescaling a local theta
frame by a unit rescales each row by its translated unit and
preserves the kernels.
\end{proof}

The entries of these covectors have an explicit theta realization.
Write $\lambda=e^{2\pi i y}$ for the multiplicative surface coordinate.
Our convention for a theta function with characteristic is
\[
 \vartheta\!\left[\begin{matrix}\alpha\\ \beta\end{matrix}\right](v\mid T)
 =\sum_{m\in\mathbb Z+\alpha} e^{\pi i T m^2+2\pi i m(v+\beta)} .
\]
Write $\theta(v)$ for the odd theta function of modulus $\tau$;
its scalar normalization cancels from all the ratios below.
In the classical symbol of the
Grekov-Zotov determinant the shift of the $a$th coordinate is
replaced by $P_a$. Theorem~2.3 and formula~(B.12) of \cite{GZ}
give the entries
\[
 \begin{aligned}
 \Xi_{ja}(z;q)&=\vartheta\!\left[\begin{matrix}
 \frac12-\frac{j+1}{N}\\ N/2\end{matrix}\right]
 (z-Nq_a\mid N\tau),\\
 W_{ja}&=\sum_{n\in\mathbb Z}(-\lambda P_a)^n\omega^{n(n-1)/2}
               \Xi_{ja}(z;q+n\eta),\qquad 0\le j<N .
 \end{aligned}
\]
Here $a=1,\ldots,N$ and only $q_a$ is shifted in the indicated entry.
The series $W_{0a}$ at $q_a=0,\ P_a=1$ fixes the characteristic and
flat translate of the principal theta line $\mathcal M_A$.
For general $q_a,P_a$, the first row shifts its two arguments by
$-Nq_a$ and $(2\pi i)^{-1}\log P_a$ on a chosen lift. Its multiplier
is consequently that of $\mathcal M_A\otimes F_a^{-1}$. Put
$s_a=W_{0a}$.
Completing the square in the characteristic theta series gives
\[
 W_{ja}(z,y)=e^{\pi i j^2\tau/N-2\pi i j(z+N/2)/N}
             \xi_a^j s_a(\sigma^j(z,y)).
\]
The exponential in front is common to the row. Thus $\mathbf W=(W_{ja})$ represents
the orbit evaluation map in the indicated frames. The momentum $P_a$
enters the initial section, while the position $q_a$ also specifies
its deck lift.

\subsection{The classical Hamiltonian current}
\label{sec:dell-classical-current}
Off the zeros of
$\det\Xi(z)$, expanding by columns gives
\begin{align*}
 \frac{\det\mathbf W}{\det\Xi}
 &=\sum_{\boldsymbol n\in\mathbb Z^N}
 \frac{\theta(z-\eta\sum_a n_a)}{\theta(z)}
 \prod_{a<b}\frac{\theta(q_a-q_b+\eta(n_a-n_b))}
                     {\theta(q_a-q_b)}
 \prod_a(-\lambda P_a)^{n_a}\omega^{n_a(n_a-1)/2}.
\end{align*}
Indeed the unshifted intertwiner determinant is proportional to
$\theta(z)\prod_{a<b}\theta(q_a-q_b)$. Shifting each column by
$n_a\eta$ changes the center of mass and produces the first theta
quotient. Write $O_k$ for the coefficient of $(-\lambda)^k$ after removal
of the common factor $\theta(z-k\eta)/\theta(z)$.
The normalized Fourier coefficients $O_k/O_0$ of the resulting
current are the classical KS Hamiltonians in this frame.
The two elliptic degenerations of this current and its marked columns
are computed in Section~\ref{sec:apexnew-edges}.
\subsubsection{The normalized characteristic matrix}
In terms of the intertwiner $\Xi=(\Xi_{ja})$ above, the orbit matrix
and its normalization are
\[
 \mathbf W(z,\lambda)=\sum_{n\in\mathbb Z}(-\lambda)^n\omega^{n(n-1)/2}
                \Xi(z-Nn\eta)\operatorname{diag}(P_a^n),\qquad
 \mathcal L(z,\lambda)=\Xi(z)^{-1}\mathbf W(z,\lambda)
\]
on $\det\Xi(z)\ne0$. Descent of the determinant extends the construction
across this choice of trivialization. The physical Hamiltonian current is
$\det\mathbf W/\det\Xi$ with its prescribed scalar theta factors.
The columns in this formula are the cyclic flag evaluations in the
Grekov-Zotov row frames. In particular each Fourier summand of
$\mathcal L$ is the factorized eRS matrix with coupling $n\eta$ and
momenta $P_a^n$. Their common diagonal conjugation gives the usual eRS
gauge. On $\det\mathcal L(z,1)\ne0$ one can instead normalize to
$L(z,\lambda)=\mathcal L(z,1)^{-1}\mathcal L(z,\lambda)$.
This divides the determinant by its evaluation at $\lambda=1$.
\cite[Theorem 2.3, equations (5.8)--(5.13) and (6.8)]{GZ} gives
the characteristic current and the Manakov representation
$\dot L=[L,A]+BL$, $\operatorname{tr}B=0$. In this representation
the determinant supplies the classical invariants. The eigenvalues
of $L(z,\lambda)$ at general parameters do not form the ordinary
commuting spectrum of a finite isospectral Lax matrix. The emergence
of an ordinary matrix pencil when $\omega=0$ will be explicit below.
Zotov also writes the normalized current as a ratio of determinants of
translated genus-two theta functions. His shift of the second argument
by $(1-\widetilde\tau)/2$, with $\omega=e^{2\pi i\widetilde\tau}$, gives
the factor $(-\lambda)^n\omega^{n(n-1)/2}$ in the $n$th summand above
\cite[(7.23)--(7.25)]{ZotovKS2026}. His interpolation proof of Poisson
commutativity applies at ovals~2 and~4. Extending that proof to the
surface determinant with both elliptic parameters present is open.

\subsection{Divisorial singularities and the marked completion scheme}
\label{sec:surface-completion}
Each linearized line $F_a$ descends through $\pi$ to a line $\bar F_a$
on $X$. Write $\bar E=\bigoplus_a\bar F_a$ and $V=\pi_*\mathcal M_A$.
By adjunction, a component of $s$ is a map $\bar F_a\to V$.
Collecting the columns gives $\bar E\to V$. Its pullback to $A$ is
the orbit evaluation map of \eqref{eq:surface-graded-flag}, since
$\pi^*V\simeq\bigoplus_{j=0}^{N-1}(\sigma^j)^*\mathcal M_A$.
Its determinant downstairs is a section of
$\det V\otimes(\det\bar E)^{-1}$.

\begin{definition}\label{def:dell-oper-singularities}
Let $D$ be a prime divisor of $A$, with local ring $R_D$ at its
generic point and uniformizer $\varpi_D$. Take the saturated
extensions of the oper flag in $E$ there and at $\sigma D$.
When the maps $\beta_i$ extend as regular maps of these graded
lines, define the \emph{multiplicity of the oper singularity} of
color $i$ along $D$ by
\[
 m_i(D)=\operatorname{length}_{R_D}\!
      \left((\sigma^*G_{i+1})_D/\beta_i(G_{i,D})\right).
\]
Equivalently $\beta_i$ is a unit times $\varpi_D^{\,m_i(D)}$ in
primitive local frames. Prescribing the divisorial singularities
means prescribing the effective divisors $\sum_D m_i(D)D$,
$1\le i<N$.
\end{definition}

The multiplicities can be computed from the orbit rows without
choosing generators of the individual $G_i$. Let $B_k$ denote the
divisorial common factor of the $k$-row minors of the first $k$ rows. Its coefficient at $D$ is the minimum of their orders at $D$.
In particular $B_0=0$, $B_1$ records common factors of the initial
covector and $B_N$ is the divisor of the top Wronskian on $A$.

\begin{theorem}\label{thm:dell-divisorial-formula}
For a theta marking the maps in Definition~\ref{def:dell-oper-singularities}
extend at every prime divisor of $A$. Their divisors are
\[
 \operatorname{div}(\beta_{N-k})=
 B_{k+1}-B_k-\sigma^*B_k+\sigma^*B_{k-1},\qquad 1\le k<N .
\]
\end{theorem}
\begin{proof}
The quotient of $E$ by the kernel of the first $k$ rows embeds in the
direct sum of their target lines. It is torsion-free and therefore
free over the discrete valuation ring $R_D$. Thus the kernels extend
as subbundles at the generic point of $D$. Transport preserves the
incidence inclusion there by the row identity in
Proposition~\ref{prop:dell-orbit-flag}. The induced line map is regular
and generically invertible, so its multiplicity is finite.

For its order, take the dual flag $K_k$ obtained by saturating the
span of the first $k$ covectors in $E^\vee$. Trivialize their theta
lines near the points of the orbit of the generic point. The wedge
of those rows has order $B_k$ in the primitive determinant line
$\det K_k$, by the maximal-minor criterion over a discrete valuation
ring. Consequently the class of the last row has order $B_k-B_{k-1}$
in $K_k/K_{k-1}$. The dual map to $\beta_{N-k}$ sends the translated
class of this row to the class of the next row in $K_{k+1}/K_k$.
Subtracting the order of the source generator from that of its image
gives the displayed divisor. Changing local trivializations multiplies
the rows by units.
\end{proof}

For $N=2$ the formula becomes
\[
 \operatorname{div}(\beta_1)
 =\operatorname{div}(s^{(0)}\wedge s^{(1)})-B_1-\sigma^*B_1 .
\]
Thus only the determinant of the two primitive rows measures the
graded map. In a local basis one can see this by applying the primitive
second covector to a generator of the kernel of the primitive first one.

At isolated points the saturated kernels may fail to be subbundles.
The closure of the graph of the regular flag and its translates in
the product of flag bundles carries their tautological extensions.
The rank-two calculation below determines an exceptional order when
the initial row has a transverse base point. A second scheme, on
$X$, records the failure of the retained columns of $\bar E\to V$
to span a bundle of rank $N-1$. Its role is to prescribe which top
Wronskians complete those columns.

For the last $i$ columns and first $i$ rows write $Q_i^+$ for the
minor. Write $Q_i^-$ for the minor obtained by replacing the first
column of that block by its predecessor. With $a=N-i+1$, $Q_0^+=1$
and the raw determinant at the top, Desnanot-Jacobi gives
\begin{equation}\label{eq:theta-orbit-qq}
 \xi_a Q_i^+(\sigma u)Q_i^-(u)
 -\xi_{a-1}Q_i^+(u)Q_i^-(\sigma u)
 =Q_{i+1}^+(u)Q_{i-1}^+(\sigma u),\qquad 1\le i<N .
\end{equation}
The two twists come from the columns exchanged in the adjacent minors.
We call the geometric Bethe model defined by this marked flag the
\emph{cyclic theta model}. Its lattice coordinate $j\in\mathbb Z/N\mathbb Z$
indexes successive evaluations of the theta section at $\sigma^j u$.
The theta sections and their flat multipliers specify transport around
this orbit. The local spin representation that would produce these Bethe equations remains open.

Here are the Bethe equations in these frames. Put
$Q_i=Q_i^+$ and $R_i(u)=Q_{i+1}(u)Q_{i-1}(\sigma u)$.
At a point $u$ of $Q_i=0$, evaluation of \eqref{eq:theta-orbit-qq}
at $u$ and at $\sigma^{-1}u$ eliminates $Q_i^-(u)$ and gives
\begin{equation}\label{eq:theta-orbit-bethe}
 \xi_{a-1}Q_i(\sigma^{-1}u)R_i(u)
       +\xi_a Q_i(\sigma u)R_i(\sigma^{-1}u)=0 .
\end{equation}
On the separated locus one can divide by the nonzero factors to obtain the
usual ratio form of the Bethe equations. On a surface these identities hold
along zero divisors. At a common zero both terms can vanish separately.
For a prescribed top section, the finite incidence condition on $X$ below
retains the multiplicities where several minors vanish together.

The polarization of $\det V$ computed from
\eqref{eq:dell-spectral-lattice} gives $N$ independent theta sections on $X$.
The centered mode coefficients obey
$O_{k+N}=\omega^k O_k$ by shifting every integer in the determinant
expansion up by one, using $\prod_aP_a=1$ and removing the common spectral
theta quotient at each index. Thus the $N$ independent mode coordinates
on the ambient theta space give $N-1$ level ratios on $O_0\ne0$.

The following converse prescribes the retained
columns themselves, including their descended line bundles.

\begin{proposition}
\label{prop:surface-finite-completion}
Fix columns $s_2,\ldots,s_N$ of generic rank $N-1$ and the flat
characteristic $\bar F_1$ of the missing column. Assume
$\bar F_a\bar F_1^{-1}$ is nontrivial for $a\ge2$ and the ideal of
maximal minors of the retained columns defines a finite scheme $B$
on $X$. Put $L=\det V\otimes(\det\bar E)^{-1}$. Then $B$ has length
$N-1$, and a prescribed section $W\in H^0(X,L)$ is the determinant
with a unique missing column if and only if $W|_B=0$ as a section
on the scheme. For a nonzero projective Wronskian the missing column
is determined up to the same scalar.
\end{proposition}
\begin{proof}
Wedge a variable first column with $s_2,\ldots,s_N$. In local frames
the resulting linear map has the signed maximal minors as coefficients.
Its image is $I_BL$. Off $B$, its kernel is exactly the span of the
retained columns. The coefficients expressing a section of the kernel
in this basis extend across the finite locus by Hartogs on the smooth
surface $X$. Hence there is an exact sequence
\[
 0\longrightarrow\bigoplus_{a=2}^N \bar F_a\otimes\bar F_1^{-1}
 \longrightarrow V\otimes\bar F_1^{-1}
 \xrightarrow{\ \wedge\ } I_B\otimes L\longrightarrow0 .
\]
Nontrivial degree-zero lines on an Abelian variety have vanishing
cohomology. By the finite projection formula the middle term has the
cohomology of $\mathcal M_A\otimes\pi^*\bar F_1^{-1}$, an ample
principal theta line up to flat twist. Its only cohomology is
one-dimensional in degree zero. The wedge is thus an isomorphism on
global sections, and $H^1(I_BL)=0$. Since $L$ has polarization
$(1,N)$, $h^0(L)=N$. Restriction to $B$ is surjective with one-dimensional
kernel. This gives $h^0(B,L|_B)=N-1$, hence the asserted length.
\end{proof}

There is a geometric sufficient condition for finiteness. Write
$H=c_1(V)$ and suppose $\operatorname{NS}(X)=\mathbb ZH$.
The bundle $\pi^*V=\bigoplus_{j=0}^{N-1}(\sigma^j)^*\mathcal M_A$
is polystable for the pulled-back polarization, so $V$ is semistable.
If the retained columns lost rank along a divisor, their saturation
would have first Chern class represented by a nonzero effective
divisor. Its slope would be at least $H^2/(N-1)$, exceeding
$\mu_H(V)=H^2/N$. This contradicts semistability. Equivalently the
length calculation gives $\int_X c_2(V)=N-1$, since
$H^2=2N$ and $\chi(V)=\chi(\mathcal M_A)=1$ on an Abelian surface.

Thus the $N-1$ conditions on $W$ are independent even when some
points of $B$ coalesce. For $N=3$ two distinct points of $B$ give two independent
evaluations on the three-dimensional space $H^0(X,L)$.
If they coalesce, the local algebra at the double point is
$\mathbb C[\varepsilon]/(\varepsilon^2)$. In a local trivialization
of $L$, restriction then records the value of $W$ and its derivative
along the tangent direction of $B$.
For $N=2$ the single point of the completion scheme $B\subset X$ is represented upstairs by
$(z,\lambda)=(2q_2+\eta,P_2^{-1})$.
At that pair the terms indexed by $n$ and $1-n$ in each of the
two rows of the retained column have opposite signs and equal
theta factors. Both entries vanish. Length one then proves that
this orbit is the entire scheme. The equation
$W(2q_2+\eta,P_2^{-1})=0$ is the rank-two geometric Bethe equation.
Thus on the marked chart of Proposition~\ref{prop:surface-finite-completion}
this completes the geometric Zoo correspondence at oval~1. The oper gives
a cyclic matrix whose proper Wronskians satisfy \eqref{eq:theta-orbit-bethe}
on their zero divisors. Its top Wronskian gives the DELL Hamiltonian level.
In the reverse direction the condition $W|_B=0$ reconstructs the
missing column for any $N$. The exceptional loci of initial-row flags live on
$A$. Independent nested minor data must also satisfy global orbit,
period and pole conditions before the proposition applies.

\par\smallskip\noindent\textbf{An exceptional order at a simple rank-two base point.}
The base locus in this calculation is the zero of the initial row on $A$. The completion scheme $B$ instead tests the retained column along an orbit on $X$. Suppose the two
entries of $s^{(0)}$ vanish transversely at a point upstairs and the
next row is nonzero there. In local frames take $s^{(0)}=(x,y)$
as parameters and write $s^{(1)}=(a,b)$. The graph closure of the
first kernel line is the blowup of $(x,y)$, since away from the
origin this line is spanned by $(-y,x)$. On the chart $y=xv$ the two
rows and their determinant give
\[
 s^{(0)}=x(1,v),\qquad W=x\bigl(b(x,xv)-v a(x,xv)\bigr).
\]
Thus the first row has exceptional vanishing order one. The determinant
also has order one because $(a(0),b(0))\ne(0,0)$. Its strict transform
meets the exceptional line in the unique direction
$[x:y]=[a(0):b(0)]$, using the other blowup chart if necessary.
At points whose translates have disjoint flag base loci the same
calculation applies on the common modification. Higher-rank
degeneracies and coincident or nontransverse loci require their own
exceptional order calculation.

The finite orbit changes the inverse problem for the adjacent minors.
After fixing local frames and the cyclic identification, a
first-order equation along an orbit has the form
$f_j-a_j f_{j+1}=r_j$, $f_N=f_0$. Substitution gives
\[
 \left(1-\prod_{j=0}^{N-1}a_j\right)f_0
 =\sum_{j=0}^{N-1}\left(\prod_{k<j}a_k\right)r_j .
\]
When the cyclic multiplier is one, the weighted orbit sum must vanish,
with a homogeneous solution still to be fixed. On a surface the zero
sets of the minors are curves. Pole cancellation at their intersections
and extension of the saturated flag are additional conditions.
At the last retained stage the common zero scheme gives a separation
map (Theorem~\ref{thm:dell-retained-darboux}). The earlier nested
relations are identities along their respective zero divisors.

The determinant gives the spectral curve. Along its smooth corank-one
locus the matrix also gives a cokernel line. The inverse problem for the Bethe divisors starts one step earlier
than Proposition~\ref{prop:surface-finite-completion}. One must recover
the nested minors with their prescribed multipliers, check compatibility
around finite translation orbits and construct the retained columns.
Only then can one test vanishing on their full rank-drop scheme.
The Fourier-Mukai inverse problem starts instead with spectral data. Section~\ref{sec:dell-support-fibration} makes this
construction explicit for the unordered centered particle configuration
on a dense open set. Recovering the ordered oper, its retained columns
and their limiting flags over a singular curve requires additional
markings and extension data.

The corresponding quantum problem is to construct local state spaces,
boundary conditions and a transfer matrix whose nested eigenfunctions
recover the ideal $I_B$ of the retained columns on $X$. For three
particles the eigenfunctions must determine both evaluations at distinct
points of $B$, or the value and the tangent derivative at a double point.
They must also satisfy the finite-orbit compatibility above. These
requirements retain the marking of the cyclic theta oper and prescribe
what a spin-chain realization must recover in the two Ruijsenaars limits
of Section~\ref{sec:apexnew-edges}.

\subsection{The centered particle system and the support curve}
\label{sec:dell-support-fibration}
On an elliptic curve the top Wronskian specifies an effective divisor of
points. At the double-elliptic oval it specifies a curve. To test whether
the corresponding particle levels are Lagrangian, we use all $N$ particle
columns. They give a length-$N$ configuration on the Abelian surface on
which Zotov writes his evaluation determinant \cite[\S7.2]{ZotovKS2026}.
On the dual surface, retaining $N-1$ columns gives the scheme $B$ of
Proposition~\ref{prop:surface-finite-completion}, which reconstructs
the missing column.
Braden and Hollowood described the reduced integrable system of a
compactified gauge theory in terms of curves on a polarized Abelian
surface and their Jacobians \cite[\S3]{HistBH}. For the particle
variables of the KS current, one can identify the map to the curve explicitly.

Put $D=\operatorname{diag}(N,1)$ and
\[
 S=\mathbb C^2/(D\mathbb Z^2+\Omega\mathbb Z^2),\qquad
 \nu_a=(2\pi i)^{-1}\log P_a,\qquad \delta_a=(-Nq_a,\nu_a)\in S .
\]
Choose lifts with $\sum_aq_a=\sum_a\nu_a=0$. Denote by $M$ the theta
line on $S$ from \cite[(7.16)--(7.23)]{ZotovKS2026}. Its Riemann
form has elementary divisors $1,N$, so $c_1(M)^2=2N$ in the intersection
pairing and $h^0(S,M)=N$. To see which sections enter the Wronskian,
write $\theta_j(Z)=\Xi_{ja}(Z;0)$ for the $j$th theta function in the
unshifted intertwiner, and put
\[
 \psi_j(Z,Y)=\sum_{n\in\mathbb Z}e^{\pi i\tau_\omega n^2+2\pi i nY}
                  \theta_j(Z-Nn\eta),\qquad 0\le j<N .
\]
The sections have the common multipliers of $M$. Translation by
$(1,0)$ acts in this frame by the distinct scalars
$e^{2\pi i(1/2-(j+1)/N)}$, so they form a basis. At
$a=(z,y+(1-\tau_\omega)/2)$ the factor from the translation of $Y$
is exactly the one giving $(-\lambda)^n\omega^{n(n-1)/2}$. Thus
\begin{equation}\label{eq:dell-surface-evaluation}
       W_{jb}(z,y)=\psi_j(a+\delta_b).
\end{equation}
This is Zotov's evaluation formula in the oper row frame.

For $\alpha\in\widehat S=\operatorname{Pic}^0(S)$ let $\mathcal P_\alpha$
be its flat line. The polarization isogeny
$\phi_M(a)=t_a^*M\otimes M^{-1}$ has kernel generated by
$e_1=(1,0)$ and $\Omega e_1/N$ modulo the lattice of $S$.
Indeed these give the dual lattice for the Riemann pairing on the
first pair of periods. Each generator has order $N$, and the second
pair of periods has elementary divisor one. In particular
\[
 S/\ker\phi_M=\mathbb C^2/
       (\mathbb Z^2+\Omega D^{-1}\mathbb Z^2)=X\simeq\widehat S .
\]
This identifies the spectral surface of the descended Wronskian,
including the fixed translation of its origin in \eqref{eq:dell-surface-evaluation}.

\begin{proposition}\label{prop:dell-theta-support}
On the centered chart with distinct $\delta_a$, put
$Z=\{\delta_1,\ldots,\delta_N\}\subset S$. The descended top Wronskian
cuts out the determinant of the evaluation map
\[
 H^0(S,M\otimes\mathcal P_\alpha)
   \longrightarrow H^0(Z,(M\otimes\mathcal P_\alpha)|_Z),
 \qquad \alpha\in\widehat S .
\]
In particular its support is the curve
$\{\alpha:H^0(S,I_Z\otimes M\otimes\mathcal P_\alpha)\ne0\}$
whenever the determinant is a nonzero section.
\end{proposition}
\begin{proof}
Both spaces in the evaluation map have dimension $N$. As $\alpha$
varies they are the fibers of vector bundles: the ample twists have
vanishing higher cohomology, and $Z$ has finite length. Pull back by
$\phi_M$. The translated sections $t_a^*\psi_j$ give a basis of the
source, and evaluation at $\delta_b$ gives the transpose of
\eqref{eq:dell-surface-evaluation}. Changes of local frames multiply
the determinant by a unit. This proves agreement as divisors, including
multiplicities. Equivalently its ideal is the zeroth Fitting ideal
of the evaluation cokernel. The determinant of the target bundle has
flat part represented by $\sum_b\delta_b=0$, since the factors are the
Poincar\'e lines at the individual points. Thus as $Z$ varies the
determinants belong to one fixed linear system on $\widehat S$.
\end{proof}

We apply Gulbrandsen's theorem to this particular support map.
Write $\widehat M$ for the dual polarization line, with the fixed
flat translate selected by the determinant convention. Its linear
system has dimension $N-1$.

\begin{corollary}\label{cor:dell-centered-integrability}
Let $N>2$ and assume $|\widehat M|$ contains a smooth irreducible curve.
On a dense open subset of the centered classical particle phase space,
the $N-1$ functions $O_r/O_0$, $1\le r<N$, are independent and
Poisson commute. Their generic common level is locally the fiber of
the support map to $|\widehat M|$ and is Lagrangian.
\end{corollary}
\begin{proof}
The distinct unordered configurations $Z$ with sum zero form an open
set in the fiber over zero of $S^{[N]}\to S$, the generalized Kummer
variety of dimension $2N-2$. The ordered particle chart maps locally
isomorphically onto this open set. On the ordered cover the natural
holomorphic symplectic form restricts to
\[
 \sum_b d\delta_{b,1}\wedge d\delta_{b,2}
     =-\frac{N}{2\pi i}\sum_b dq_b\wedge d\log P_b .
\]
Both sides are restricted to the two center constraints. Gulbrandsen
identifies the map $Z\mapsto\{\alpha:H^0(S,I_Z\otimes M\otimes\mathcal P_\alpha)
\ne0\}$ with a rational Lagrangian fibration of this Kummer variety
onto the dual linear system
\cite[Theorem~1.3 and \S3, (11)--(13)]{GulbrandsenKummer}.
Consequently the pullbacks of affine coordinates on its base are
independent and in involution on the regular locus.

To identify those coordinates in the particle normalization, expand
the determinant before dividing by its value at a spectral point.
The intertwiner determinant contributes one common particle factor
$C(q)$ proportional to $\prod_{a<b}\theta(q_a-q_b)$. The factor
$\theta(z)$ in $\det\Xi(z)$ cancels the denominator in the current
of Section~\ref{sec:dell-classical-current}. Hence
\begin{align}
 \det\mathbf W(z,y)&=C(q)\sum_{r=0}^{N-1}O_r F_r(z,y),\nonumber\\
 F_r(z,y)&=\sum_{l\in\mathbb Z}(-\lambda)^{r+lN}
 \omega^{lr+Nl(l-1)/2}\theta\bigl(z-(r+lN)\eta\bigr).
 \label{eq:dell-support-fourier}
\end{align}
Here we grouped modes using $O_{k+N}=\omega^kO_k$. The $F_r$ have
disjoint Fourier indices modulo $N$ and are linearly independent.
The support map is dominant and pullback of sections by the isogeny
is injective. Its projective linear system therefore spans an
$N$-dimensional vector space in this frame. Formula
\eqref{eq:dell-support-fourier} identifies that space with the span of
the $F_r$. The coordinates of the support curve are
$[O_0:\cdots:O_{N-1}]$, and division by $O_0$ gives the asserted
Hamiltonians.
\end{proof}

For $N=2$ there is a direct verification in the marking already used
in this section. The point $b=(2q_2+\eta,-\nu_2)$ on $X$ determines
the member of the theta pencil through $b$ away from its base locus.
It varies locally with both particle coordinates and
\[
 db_1\wedge db_2
    =-\frac{1}{2\pi i}\sum_{a=1}^{2}dq_a\wedge d\log P_a
\]
on the centered slice. The pencil is nonconstant since its two
sections are independent. Its single ratio $O_1/O_0$ therefore has
nonzero differential at a generic point, and a regular level is a
Lagrangian curve.

One can restore the central pair on logarithmic lifts. Set
$\bar q=N^{-1}\sum_a q_a$, $\bar\nu=N^{-1}\sum_a\nu_a$ and write the
relative data as $\widetilde q_a=q_a-\bar q$ and
$\widetilde P_a=P_a e^{-2\pi i\bar\nu}$. Each term of $O_r$ depends
only on position differences and is homogeneous of degree $r$ in the
$P_a$. Thus
\[
 \frac{O_r(q,P)}{O_0(q,P)}
   = e^{2\pi ir\bar\nu}
       \frac{O_r(\widetilde q,\widetilde P)}
            {O_0(\widetilde q,\widetilde P)},\qquad
 \frac{O_N(q,P)}{O_0(q,P)}=\prod_aP_a .
\]
The symplectic form splits into its relative part and
$2\pi i N\,d\bar q\wedge d\bar\nu$. The central character supplies
the $N$th independent commuting integral on the full local chart.

The smooth-member hypothesis holds, for example, on an indecomposable
Abelian surface \cite[Remark~1.4]{GulbrandsenKummer}. The argument
uses the dense open set on which the rational fibration is defined.
It identifies the classical levels without specifying a full marked
oper over a singular support curve.

\subsection{Separated coordinates from the retained Wronskian minors}
\label{sec:dell-minor-separation}
Braden and Hollowood describe separation for a family of curves on an
Abelian surface by requiring a curve to pass through $N-1$ points
\cite[\S3, (3.5)--(3.13)]{HistBH}. Ganguli, Ganor and Gill
compute commuting theta-minor ratios from such points
\cite[\S5]{GGGSeparated}. The Hilbert-scheme description of
separation for Hitchin and Mukai systems is developed in
\cite{GNRHilbert}. In the oper construction the
points can be found from the particles. Delete the first column of
$\mathbf W$ and take the common zeros of the maximal minors on $X$.
We compute the symplectic form of this map with the elliptic
parameters and the coupling held fixed.

Write $r=N-1$, $\phi=\phi_M:S\to X$, and $\kappa_X=dz\wedge dy$.
Use the origin of \eqref{eq:dell-surface-evaluation}, so that
$\kappa_S=\phi^*\kappa_X$ has the same expression on the cover.
Let $T=S^r$ have coordinates $\delta_2,\ldots,\delta_N$ and set
$\delta_1=-\sum_{j=2}^N\delta_j$. Thus the first column is distinguished,
and the last $r$ particle points are independent. Let $U\subset T$
be the open set where the retained matrix has generic rank $r$, its
maximal minors have finite common zero scheme, and the characters
satisfy Proposition~\ref{prop:surface-finite-completion}.
On its finite flat locus the scheme $B$ defines a map
$\beta:U\to X^{[r]}$ to the Hilbert scheme of $r$ points.
Here and below we shrink $U$ to that locus. Write $\kappa_X^{[r]}$
for the holomorphic two-form that equals the sum of the surface
forms at distinct points \cite[Proposition~5]{BeauvilleHilbert}.

\begin{shufflelemma}[Nonemptiness of the retained chart]
For $N>2$, assume the smooth-member hypothesis of
Corollary~\ref{cor:dell-centered-integrability} and the generic
distinctness of the flat characters in
Proposition~\ref{prop:surface-finite-completion}. Then $U$ is nonempty.
\end{shufflelemma}
\begin{proof}
The support map of the generalized Kummer fibration is dominant.
Thus we can choose a centered ordered configuration with distinct
characters and nonvanishing particle prefactor whose determinant cuts
out a smooth irreducible curve $C$ on $X$. At the generic point of $C$
the matrix has rank $N-1$, since vanishing of all cofactors would
force the differential of a local equation of $C$ to vanish there.
Choose $N-1$ independent columns at this point and order the particles
so these columns come last. Their rank can drop only on $C$. The
closed rank-drop locus misses its generic point and hence is finite.
Properness and upper semicontinuity of fiber dimension give a nonempty
open set of finite fibers. Proposition~\ref{prop:surface-finite-completion}
gives their length and generic flatness gives the required open set.
\end{proof}

\begin{theorem}\label{thm:dell-retained-darboux}
Suppose $U$ is nonempty. For every $N\ge2$, with
$\Sigma=\sum_{j=2}^N\delta_j:T\to S$, the two-form of the map to the
retained scheme is
\begin{equation}\label{eq:dell-minor-pullback}
 \beta^*\kappa_X^{[r]}
 =\frac1N\left(\sum_{j=2}^N\delta_j^*\kappa_S+
                       \Sigma^*\kappa_S\right)
 =-\frac{1}{2\pi i}\sum_{a=1}^N dq_a\wedge d\log P_a .
\end{equation}
In particular $\beta$ is locally invertible on $U$. Generically $B$
consists of $r$ distinct points. Ordering them locally and writing
$b_i=(z_i,y_i)$ and $\lambda_i=e^{2\pi i y_i}$ gives separated pairs
$(z_i,\lambda_i^{-1})$. In the particle convention their form is
\begin{equation}\label{eq:dell-separated-canonical}
 \sum_{a=1}^N dq_a\wedge d\log P_a
       =\sum_{i=1}^{r}dz_i\wedge d\log(\lambda_i^{-1}).
\end{equation}
\end{theorem}

\begin{proof}
Pull the incidence scheme back from $X\times U$ to $S\times U$.
By \eqref{eq:dell-surface-evaluation}, its transpose matrix is the
evaluation morphism
\[
 H^0(S,M)\otimes\mathcal O\longrightarrow
       \bigoplus_{j=2}^N m_j^*M,\qquad
 m_j(a,\delta)=a+\delta_j .
\]
A fixed translation of $a$ has no effect on the calculation. Write
$h_j=m_j^*c_1(M)$. The ranks are $r+1$ and $r$. Failure of surjectivity
has codimension two here because the incidence is finite and flat over
$U$. Apply the Thom-Porteous formula to the dual morphism
\cite[Theorem~14.4]{FultonIntersection}. Its degree-two Chern class is
\begin{equation}\label{eq:dell-retained-porteous}
 \left[\prod_{j=2}^N(1-h_j)^{-1}\right]_2
     =\sum_{j=2}^N h_j^2+\sum_{2\le i<j\le N}h_i h_j .
\end{equation}
The squares $h_j^2$ occur because the Chern class of the source of
the dual morphism enters through its inverse.

Let $\operatorname{pr}:S\times T\to T$, and put
$\kappa_a=\operatorname{pr}_S^*\kappa_S$. The universal length-$r$
incidence correspondence sends $[\kappa_X]$ to $[\kappa_X^{[r]}]$:
on the distinct-point locus it is the sum over the $r$ graphs, and
the correspondence extends the holomorphic form over the Hilbert
scheme. Its universal family is flat, so the class of its pullback
over $U$ is the class of the incidence just computed downstairs.
Upstairs every spectral point is counted $\deg\phi=N^2$ times.
It follows that the restriction to $U$ of
\[
 \frac1{N^2}\operatorname{pr}_*
    \left(\kappa_a\smile
       \left[\sum_j h_j^2+\sum_{i<j}h_i h_j\right]\right)
\]
is the cohomology class of $\beta^*\kappa_X^{[r]}$.

Here the integration can be performed with invariant forms. Choose
a translation-invariant $(1,1)$ representative of $c_1(M)$ and
use $\int_S c_1(M)^2=2N$. On logarithmic lifts write
$\delta_j=(Z_j,Y_j)$ and let
$K_{ij}=dZ_i\wedge dY_j+dZ_j\wedge dY_i$. Then
\[
 \operatorname{pr}_*(\kappa_a h_j^2)=2N\,dZ_j\wedge dY_j,\qquad
 \operatorname{pr}_*(\kappa_a h_i h_j)=N K_{ij}\quad(i\ne j).
\]
Indeed $\kappa_a$ supplies both holomorphic differentials along the
fiber. Each $h_j$ must supply one antiholomorphic fiber differential
and one holomorphic differential of $\delta_j$. In the square this
gives $\int_S c_1(M)^2$ times $dZ_j\wedge dY_j$. Polarizing that
quadratic expression gives the mixed formula. Summing the terms of
\eqref{eq:dell-retained-porteous} gives the first expression in
\eqref{eq:dell-minor-pullback}.

This calculation determines the forms themselves. The map from
the smooth projective $T$ to the projective Hilbert scheme is
rational. Its pulled-back holomorphic form extends across the
indeterminacy set, which has codimension at least two. For a
smooth projective variety the kernel of $H^2(T,\mathbb C)\to
H^2(U,\mathbb C)$ is spanned by classes of boundary divisors, of
type $(1,1)$, by the cohomology sequence with supports. Thus two
global holomorphic two-forms whose classes agree on $U$ coincide.
In particular components of a determinantal locus above excluded
particle configurations do not change this identity.

Finally $\Sigma=-\delta_1$, and inversion preserves $\kappa_S$.
Substitution of $\delta_a=(-Nq_a,(2\pi i)^{-1}\log P_a)$ gives the
second equality in \eqref{eq:dell-minor-pullback}. On the $r$
independent particle points the coefficient matrix of the first
form is $(I_r+J_r)/N$, where $J_r$ is the $r\times r$ matrix
with every entry equal to one. It is nonsingular. Since
$\dim T=\dim X^{[r]}=2r$, the differential of $\beta$ is invertible
and its image is dense. It therefore meets the open set of distinct
points, where the Hilbert form gives \eqref{eq:dell-separated-canonical}.
\end{proof}

There are two scalar theta equations for each separated pair.
At a reduced point the retained $(r+1)$-by-$r$ matrix has rank
$r-1$: at smaller rank all its maximal minors would have zero
differential there. Permute rows and columns to put an invertible
$(r-1)$-by-$(r-1)$ block $D$ in the upper left. In the resulting
local frames the equations are
\[
 \mathbf W_{\mathrm{ret}}(z,y)=\begin{pmatrix}D&u\\ V_0&w\end{pmatrix},
 \qquad w(z_i,y_i)-V_0(z_i,y_i)D(z_i,y_i)^{-1}u(z_i,y_i)=0 .
\]
Here $w$ has two entries. Their corrected values generate the ideal
of the point, by row elimination. The theta series
\eqref{eq:dell-surface-evaluation} give all entries. For $r=1$
the two equations are the entries of the retained column itself.

For instance the nonempty-chart hypothesis holds when
$\operatorname{NS}(X)=\mathbb Z c_1(V)$. At a fixed $a$ one can
choose $r$ independent point evaluations of $H^0(S,M)$ successively:
a nonzero remaining section has a point at which it does not vanish.
The finite-locus argument following
Proposition~\ref{prop:surface-finite-completion} then applies.
Distinct characters are generic, and generic flatness gives the required
open subset. There are also genuine exceptional parameters. At
$\eta=0$ the $j$th retained particle column has the scalar factor
$\sum_n(-\lambda P_j)^n\omega^{n(n-1)/2}$ in all its entries.
Its zero gives an entire elliptic curve of rank drop.

\begin{corollary}\label{cor:dell-minor-separation}
On the regular centered chart with $O_0\ne0$, the $r$ relative
Hamiltonians $H_k=O_k/O_0$ are recovered from the separated points by
\begin{equation}\label{eq:dell-minor-interpolation}
 F_0(b_i)+\sum_{k=1}^r F_k(b_i)H_k=0,\qquad 1\le i\le r ,
\end{equation}
where the $F_k$ are the theta series of
\eqref{eq:dell-support-fourier}, evaluated in a local frame. These
Hamiltonians are generically independent and Poisson commute.
\end{corollary}
\begin{proof}
Proposition~\ref{prop:surface-finite-completion} makes the restriction
of the theta space to $B$ surjective with a one-dimensional kernel.
On the reduced locus the rows $(F_0(b_i),\ldots,F_r(b_i))$ give its
evaluation matrix. Indeed all $F_k$ have the same multipliers. The
unit periods in $z$ and $y$ act by $-1$ and $1$. Under
$(z,y)\mapsto(z+\tau,y-\eta)$ the odd theta multiplier combines
with the shift of $\lambda$ to give $-e^{-\pi i\tau-2\pi iz}$.
Under $(z,y)\mapsto(z-N\eta,y+\tau_\omega)$, reindexing the series
by $N$ gives $(-\lambda)^{-N}$. The $N$ modes have disjoint Fourier
residues modulo $N$, so they form a basis of this theta space. Hence
when $O_0\ne0$ the square matrix $A_{ik}=F_k(b_i)$, $1\le i,k\le r$,
is invertible and $H=-A^{-1}(F_0(b_i))_i$. Choosing another frame
scales an entire row and leaves this solution unchanged.

At fixed projective coefficients each $b_i$ varies on the same
spectral curve $C_H=\{F_0+\sum_k H_kF_k=0\}$. Order the points and choose a local inverse of $\beta$. On this
sheet the regular level identifies with an open subset of $C_H^r$.
Ordering alone leaves the generic degree $N^2 r!$ of the marked
particle map (Proposition~\ref{prop:dell-retained-degree}), already
four when $N=2$. The level has dimension $r$ on each sheet,
and each summand $dz_i\wedge dy_i$ restricts to zero along its smooth
curve factor. Since the separated chart has dimension $2r$, the map
to the $r$ coefficients is dominant with generic differential rank
$r$. Its regular fibers are Lagrangian. The determinant construction is related to the algebraic
separation criterion of Enriquez and Rubtsov \cite{DellER}. Here we
can read off involution one separated pair at a time. Write $f=F_0+\sum_k H_kF_k$. Differentiating
the interpolation equations, with $d_b f$ denoting the differential
in the surface argument at fixed $H$, gives
\[
 dH_k=-\sum_{i=1}^{r}(A^{-1})_{ki}\,d_b f(b_i).
\]
In the $i$th symplectic plane the differentials of any two Hamiltonians
are multiples of the same covector. Their contribution to the Poisson
bracket therefore vanishes for every $i$ separately.
Restoring the central pair as above gives $N$ independent commuting
integrals on the full local classical phase space.
\end{proof}

For $N=2$, the sole point is $(z_1,\lambda_1)=(2q_2+\eta,P_2^{-1})$.
Thus $dz_1\wedge d\log(\lambda_1^{-1})=2\,dq_2\wedge d\log P_2$,
the centered two-particle form, and
$H_1=-F_0(b_1)/F_1(b_1)$. For $N=3$ the two distinct points give
a $2$-by-$2$ system \eqref{eq:dell-minor-interpolation}. In retained
particle coordinates the numerator of the first form in
\eqref{eq:dell-minor-pullback} is
$2\,dZ_2\wedge dY_2+2\,dZ_3\wedge dY_3+K_{23}$.
Here $K_{23}=dZ_2\wedge dY_3+dZ_3\wedge dY_2$. The mixed term records the variation of the omitted particle as the
two retained particles move. At a collision the Hilbert-scheme
identity still applies wherever $\beta$ is regular, while the two
individual points cease to be coordinates.

The separated coordinates have a finite ambiguity in the marked
particle space. It can be computed without inverting the theta
functions.

\begin{proposition}\label{prop:dell-retained-degree}
Suppose that the open set $U$ of Theorem~\ref{thm:dell-retained-darboux}
is nonempty. For the particle torus $T=S^r$, the rational map
$\beta:T\dashrightarrow X^{[r]}$ has generic degree $N^2r!$.
With the omitted particle distinguished, its general fiber is one
orbit under permutations of the retained particles and their
simultaneous translations by $\ker\phi$. The induced map from the
quotient is birational.
\end{proposition}
\begin{proof}
Write $\kappa_T=\sum_{j=2}^N\delta_j^*\kappa_S$. The determinant of
$(I_r+J_r)/N$ is $N^{1-r}$, so
$(\beta^*\kappa_X^{[r]})^r=N^{1-r}\kappa_T^r$.
Integrate the top holomorphic form times its complex conjugate. For
a dominant generically finite rational map the ratio of the pullback
integral to the target integral is its degree, by change of variables
on a resolution of its graph. The product integral for $\kappa_T^r$
is $N^{2r}$ times the corresponding integral on $X^r$, since
$\phi^r$ has that degree. The latter integral is $r!$ times the
integral on $X^{[r]}$, by ordering distinct points. The resulting
degree is $N^{2-2r}N^{2r}r!=N^2r!$.

Permuting columns preserves their maximal-minor ideal. Translating
all retained particles by $c$ translates the rank-drop scheme by
$-\phi(c)$, by the evaluation formula. For $c\in\ker\phi$ this fixes
$B$, and the omitted particle translates by $-rc=c$ because $Nc=0$.
These symmetries act freely at a general ordered configuration. Their
order equals the degree just computed.
\end{proof}

\input{sections/dell-parabolic}

\subsection{Degenerations to the two Ruijsenaars systems}
\label{sec:apexnew-edges}
The two elliptic parameters of the surface can degenerate separately.
On the regular charts one can follow all the transported rows and the
finite scheme defined by the retained columns. We give this calculation
for each $N\ge2$. Throughout this section a column is marked by its
position in an ordered splitting. Forgetting that marking loses the
hyperplane section of the spectral line appearing in the second limit.

\subsubsection{First-order splitting of the two eRS momentum branches}
In rank two put $d=q_1-q_2$, $A_\pm=\theta(d\pm\eta)/\theta(d)$
and $D_\pm=\theta(d\pm2\eta)/\theta(d)$. Extract the coefficient
of $(-\lambda)^k$ and strip its common factor
$\theta(z-k\eta)/\theta(z)$, calling the result $O_k$. The Fourier
sum above gives
\[
 O_1=A_+P_1+A_-P_2+O(\omega^2),\qquad
 O_0=1+\omega\bigl(D_+r+D_-/r\bigr)+O(\omega^2),
 \qquad r=P_1/P_2 .
\]
Indeed the first correction at total Fourier degree zero comes from
$(1,-1)$ and $(-1,1)$, while the next two terms at total degree one
have order two in $\omega$. Fix $P_1P_2$ and the common leading
value of $O_1$ at a regular eRS level. The two momenta exchange
$A_+P_1$ and $A_-P_2$, hence exchange $r$ with
$r'=(A_-/A_+)^2/r$. Their first denominator corrections differ by
\[
 \left(D_+-D_- A_+^2/A_-^2\right)(r-r').
\]
This is generically nonzero. The first factor is already nonzero
at $d=-2\eta$ for generic $\eta$, and the second vanishes only at
a branch collision. For common $O_1|_{\omega=0}\ne0$, the normalized
Hamiltonian $O_1/O_0$ consequently separates the two old momenta to
first order. A lift of the Bethe assignment at oval~3 must deform
the momentum branches or their spectral data with $\omega$.

\subsubsection{Specialization of the marked point in rank two}
\label{sec:night-boundary}
Take $N=2$, $q_1+q_2=0$, $P_1P_2=1$ and
$\xi_a=e^{2\pi i q_a}$. Write $t=e^{2\pi i\eta}$, and denote
the spectral coordinate on the second factor of the surface by
$\lambda_s$. In the rank-two completion problem the retained column
is the second. Its two rows vanish at the orbit of
\[
 z_*=2q_2+\eta,\qquad \lambda_s=r=P_2^{-1}.
\]
The length-one condition reads $W(z_*,r)=0$. Its limits
give two rather different kinds of spectral data.

\par\smallskip\noindent\textbf{The boundary at oval~2.}
Keep $\omega,t$ fixed and let $\operatorname{Im}\tau\to\infty$.
Put $S_a(v)=\theta_\omega(P_a v)$ in the Jacobi triple-product
normalization $\theta_\omega(\omega v)=-v^{-1}\theta_\omega(v)$.
In the chart $z=\tau/2+z_0$ the two leading rows, after a common
factor is removed from the second row, give
\[
 W_2(v)=\xi_2S_1(v)S_2(tv)-\xi_1 S_1(tv)S_2(v).
\]
In the fixed-$z$ chart both leading terms of the second theta
characteristic contribute. Expanding $\vartheta_2(a\mid 2\tau)$
as $e^{\pi i\tau/2}(e^{\pi ia}+e^{-\pi ia})$ to leading order
and using $\vartheta_3(a\mid 2\tau)\to1$ gives the rescaled determinant
\[
 e^{\pi iz}W_2(v/t)-e^{-\pi iz}W_2(v).
\]
In this frame the sign of the second row agrees with that of the
Grekov-Zotov intertwiner. Substituting the marked point, on the
locus where the denominators are nonzero, gives
\begin{equation}
 \frac{W_2(r)}{W_2(r/t)}
   =e^{2\pi i z_*}=t\frac{\xi_2}{\xi_1}
   =-\frac{\xi_2}{\xi_1}\frac{S_2(tr)}{S_2(r/t)} .
 \label{eq:night-root-limit}
\end{equation}
The last equality uses $P_2r=1$ and
$\theta_\omega(t)=-t\theta_\omega(t^{-1})$.

This calculation fixes the comparison with the elliptic oper of
\cite{KZell,KZrank}. In its coordinate $x=v^{-1}$ the shift is
$q_{\rm op}=t^{-1}$. The lower and upper components are
$S_2(x^{-1})$ and $S_1(x^{-1})$, and the wedge coefficients are
$\xi_2,-\xi_1$. Thus the squared twist in the determinant-one
convention is $\zeta^2=\xi_1/\xi_2$.
The automorphy $W_2(\omega v)=(tP_1P_2v^2)^{-1}W_2(v)$
retains the Abel constant $tP_1P_2$ in the inverse coordinate.
In comparing the centered odd-theta current with the
determinant at oval~2, one also chooses $t^{1/2}$.
For a Fourier index $(n_1,n_2)$ the multiplicative Vandermonde
ratio carries $t^{n_2}$, whereas the centered nodal odd-theta
ratio carries $t^{-(n_1-n_2)/2}$ multiplying the same rational
factor. Their quotient $t^{(n_1+n_2)/2}$ is the rescaling of the
spectral argument in the centered current. Equation~\eqref{eq:night-root-limit}
reaches the one-root, degree-two-wedge chart. Its auxiliary weight is
$K-2d=2-2=0$. The independent Felder-Varchenko variable still
parametrizes the universal flat coefficient line. On this edge $v$
is a spectral coordinate and $r$ the position of a root. The degree
argument for $K=2d$ on the limiting elliptic curve uses a non-torsion
step. On the original surface the lift has finite order. The additional
flat summands there are part of the construction. The length of $B$
counts linear conditions on a determinant section, and cannot be
substituted for the weight of a putative DELL quantum vector.

\par\smallskip\noindent\textbf{The boundary at oval~3.}
Keep $\tau,\eta$ fixed and take $\omega\to0$. Only the indices
$0,1$ survive in each column. In arbitrary rank the matrix becomes
$\Xi(z)-v\Xi(z-N\eta)\operatorname{diag}(P_a)$.
For $N=2$ write $d=q_1-q_2$ and $\theta=\vartheta_1(\cdot\mid\tau)$.
Dividing its determinant by $\det\Xi(z)$ gives
\[
 1-v\frac{\theta(z-\eta)}{\theta(z)}H_1
 +v^2 P_1P_2\frac{\theta(z-2\eta)}{\theta(z)} .
\]
The spectral parameter $v$ is the reciprocal Lax eigenvalue.
The marked point gives
\[
 H_1=
 \frac{P_1\theta(d+\eta)+P_2\theta(d-\eta)}{\theta(d)} .
\]
Indeed $z_*-\eta=-d$ and $r=P_2^{-1}$. On the smooth,
nonspecial split chart, write $\mathcal M$ for the limiting
cokernel spectral line, $\mathcal M_0$ for the fixed auxiliary
line and $P_+$ for the pole branch. With the extension constructed in Section~\ref{par:hom3}, Abel inversion gives the evaluation divisor $D$ from
$\mathcal O(D)=\mathcal M_0(2P_+)\otimes\mathcal M^{-1}$.
The Baker-Akhiezer evaluations at $D$ reconstruct the flag at oval~3. Its translation is $x\mapsto x-\eta$ on the particle
construction. The order-two surface translation supplied the original
marking. The arbitrary-rank specialization on the separated chart is proved below. Its extension to collisions requires the limiting spectral sheaf.

\subsubsection{The multiplicative-coordinate boundary $1\to2$}
\label{sec:boundary-1-2}
Write $\beta=N/2$ and $\alpha_j=1/2-(j+1)/N$ for the two characteristics of
row $j$ of $\Xi$. Let the position parameter $p=e^{2\pi i\tau}$
tend to zero while $\omega$,
$t$, $P_a$ and the $\xi_a$ are held fixed. Write
\[
 h=1-N/2,\qquad v=t^h\lambda,\qquad
 R_j(v)_a=\xi_a^j\theta_\omega(P_a t^j v),\qquad
 \theta_\omega(x)=\sum_{n\in\mathbb Z}(-x)^n\omega^{n(n-1)/2}.
\]
Powers with a half-integral exponent use the chosen additive lifts.
Define the row determinant
\[ D(v)=\det(R_0(v),\ldots,R_{N-1}(v)).\] We use the single column frame $\xi_a^{-h}$ for all rows.

\begin{proposition}\label{prop:apexnew-rows}
Let $z=c\tau+z_0$ with $z_0$ bounded. Divide row $j$ by
\[
 \exp\!\big(\pi i\tau(N\alpha_j^2+2c\alpha_j)
                  +2\pi i\alpha_j(z_0+\beta)\big).
\]
For $c=1/2$ the resulting rows tend to $R_j(v)$ for every $j$.
For $c=0$ they tend to $R_j(v)$ for $j<N-1$, and the final row tends to
\[
 R_{N-1}(v)+(-1)^N Z R_{-1}(v),\qquad Z=e^{2\pi i z_0}.
\]
In these frames the full determinants tend, respectively, to
$D(v)$ and $D(v)-Z D(v/t)$. Every proper initial-row minor tends
in both charts to the corresponding minor of the cyclic matrix at oval~2.
\end{proposition}
\begin{proof}
Interchange the two theta sums and first sum the momentum index.
The $m$th term in row $j$ is a scalar times
$\xi_a^{-Nm}\theta_\omega(P_a t^{-Nm}\lambda)$.
After division by the displayed row factor, the term $m=\alpha_j+k$
carries the power
\[
 (e^{\pi i\tau})^{Nk^2+2(N\alpha_j+c)k}.
\]
For $c=1/2$, the exponent vanishes only at $k=0$. For $c=0$ the
only additional zero occurs at $j=N-1$, $k=1$. The remaining terms
tend locally uniformly to zero on compact sets of the finite chart.
Indeed the growth of the momentum theta sum in $k$ is bounded by
$\exp(C_1k^2+C_2|k|+C_3)$ there, while the coordinate Gaussian
decays as $\exp(-\pi N\operatorname{Im}\tau\,k^2+O(|k|\operatorname{Im}\tau))$.
Extracting the surviving terms and using $-N\alpha_j=h+j$ gives
the two row formulas. The additional last-row term has scalar
$e^{2\pi i(z_0+N/2)}$. Cyclically moving $R_{-1}$ to the front of
the determinant contributes $(-1)^{N-1}$ and
$R_{j-1}(v)=R_j(v/t)\operatorname{diag}(\xi_a^{-1})$.
This proves the determinant formula since $\prod_a\xi_a=1$.
\end{proof}

Thus the half-period chart yields the full split degree-one flag where
its row ranks have the expected values. The limiting Wronskian
has multiplier
\[
 D(\omega v)=
 \frac{(-1)^N D(v)}{v^N t^{N(N-1)/2}\prod_aP_a}.
\]
In the inverse spectral coordinate the step is $t^{-1}$. This records
the Abel constant required for the comparison with the elliptic
degree-one chart. The two charts serve different purposes. The fixed
coordinate retains the extra scalar $Z$ which separates the points of
the surface completion scheme.

\subsubsection{The graph of the retained-column scheme}
\label{sec:apexnew-graph}
Restrict the rows to the columns $C=\{2,\ldots,N\}$, and denote
this restriction by a superscript $C$. Put
$A(v)=\det(R_0^C,\ldots,R_{N-2}^C)$.
When nonzero, $A(v)$ is a section of degree $N-1$ on
$\mathcal{E}_{\tau_\omega}=\mathbb C^*/\omega^{\mathbb Z}$,
where $\omega=e^{2\pi i\tau_\omega}$.
In the fixed-coordinate chart put
\[
 U(v)=\det(R_0^C,\ldots,R_{N-3}^C,R_{-1}^C),\quad
 V(v)=\det(R_0^C,\ldots,R_{N-3}^C,R_{N-1}^C).
\]
For $N=2$ these determinants have just the specified last row.

\begin{proposition}
\label{prop:apexnew-graph}
Suppose $A$ has simple zeros $v_b$ modulo $\omega$ and
$A(tv_b)A(v_b/t)\ne0$ at each zero. The retained-column scheme in
the fixed-coordinate limit consists of $N-1$ reduced points. In local
lifts their coordinates are
\[
              v=v_b,\qquad Z=(-1)^{N+1}V(v_b)/U(v_b).
\]
Each of these points lifts uniquely in a neighborhood to the
maximal-minor scheme with both elliptic parameters present. When the nearby fibers are in the
finite-completion chart, the resulting sections exhaust those fibers.
\end{proposition}
\begin{proof}
The minor $U(v)$ is $(-1)^{N-2}\prod_{a\in C}\xi_a^{-1}$ times
$A(v/t)$. At a zero of $A$, the rows $R_0^C,\ldots,R_{N-3}^C$
are therefore independent, and their span contains $R_{N-2}^C$.
If $V$ were zero there too, $R_{N-1}^C$ would belong to that span.
This would force $\det(R_1^C,\ldots,R_{N-1}^C)=0$, contrary to
$A(tv_b)\ne0$. The maximal-minor ideal is locally generated by
$A(v)$ and $V(v)+(-1)^N ZU(v)$. To see this, invert one nonzero
minor of the first $N-2$ rows and eliminate their pivot columns.
The remaining two entries generate the ideal. The derivatives in
the two coordinates have nonzero Jacobian determinant at the stated
point, so it is reduced. The same local elimination works for the
normalized analytic family. The expansions used in
Proposition~\ref{prop:apexnew-rows} are holomorphic in $e^{\pi i\tau}$
after choosing these frames, and the implicit function theorem lifts
the point. Distinct $v_b$ modulo $\omega$ give distinct local sections
on the quotient for sufficiently small $e^{\pi i\tau}$. There are as many sections
as the length $N-1$ of a finite fiber with both elliptic parameters present.
\end{proof}

The separated assumptions are nonvacuous. For instance take distinct
$\xi_a$, and choose distinct simple zeros of the $N-1$ separate theta
columns at $t=1$. Then $A(v)$ is their product times a nonzero
Vandermonde. Simple zeros persist for $t$ close to one, and for
sufficiently small nonzero step the translates are distinct and avoid
the other zeros. In using the root equation below one also excludes
zeros of its displayed lower and upper denominators.

Let $B(v)$ be the minor of rows $0,\ldots,N-3$ on columns
$3,\ldots,N$, with $B=1$ at $N=2$. In the adjacent-minor identity
of the split flag eliminate the complementary $(N-1)$st minor at
$v_b$ and $v_b/t$. At a regular zero this gives
\[
 Z=\frac{D(v_b)}{D(v_b/t)}
 =-\frac{\xi_2}{\xi_1}\,
   \frac{A(tv_b)}{A(v_b/t)}\frac{B(v_b)}{B(tv_b)}.
\]
The first equality is the vanishing of the fixed-chart top determinant
at the graph point. Conversely a prescribed top section $D_*$ with the
same characteristic vanishes in the surface limit exactly when
$D_*(v_b)=Z_bD_*(v_b/t)$ at every graph point. These are the terminal
nested Bethe conditions for the already retained lower flag. All its
other adjacent relations descend in the half-period chart. At $N=2$
one finds $v_b=P_2^{-1}$, $Z_b=t\xi_2/\xi_1$ and $B=1$.
The variable $v$ is a spectral coordinate. The independent universal
flat line of the FV construction continues to have its own parameter.
This argument does not give a simultaneous inverse from arbitrary
independently prescribed nested zeros, nor does it treat a collision
with a translated divisor or a loss of rank in the pivot block.

\subsubsection{The momentum degeneration $1\to3$}
\label{sec:boundary-1-3}
Now fix the coordinate curve and send $\omega\to0$. On compact
subsets with $0<|\lambda|<\infty$ the only surviving terms in
each entry of $\mathbf W$ have $n=0,1$. The remaining series is $O(\omega)$
locally uniformly, including the first derivatives in the coordinates.
Consequently
\[
 \mathbf W_0(z,\lambda)=\Xi(z)-\lambda\Xi(z-N\eta)\operatorname{diag}(P_a),
 \qquad L_{\rm RS}(z)=\Xi(z)^{-1}\Xi(z-N\eta)\operatorname{diag}(P_a).
\]
Every retained minor converges in these frames. Away from zeros of
$\det\Xi$, the spectral curve has equation
\[
 \frac{\det\mathbf W_0}{\det\Xi}
 =\det(I-\lambda L_{\rm RS}(z))
 =\sum_{I\subseteq\{1,\ldots,N\}}(-\lambda)^{|I|}
 \frac{\theta(z-|I|\eta)}{\theta(z)}
 \prod_{a\in I,\,b\notin I}\frac{\theta(q_a-q_b+\eta)}
                                     {\theta(q_a-q_b)}
 \prod_{a\in I}P_a .
\]
This follows by choosing the shifted columns indexed by $I$ in the
theta determinant. The interaction factors internal to $I$ cancel.
The leading and final terms fix both the reciprocal-eigenvalue
convention and the center. For two particles the linear coefficient
after removing the common theta quotient is
$P_1\theta(q_1-q_2+\eta)/\theta(q_1-q_2)
 +P_2\theta(q_1-q_2-\eta)/\theta(q_1-q_2)$.

The marked scheme carries more than this equation. In the
$\det\Xi\ne0$ chart a rank drop of the retained columns means that
there is a nonzero vector $u$ with
\[
 u_1=0,\qquad L_{\rm RS}(z)u=\lambda^{-1}u.
\]
At a simple point this is the zero of a coordinate projection of the
right eigenline. The determinantal ideal retains its multiplicity.
Since left multiplication by an invertible matrix preserves maximal
minor ideals, the use of $\Xi^{-1}$ gives the same scheme there.
The following argument verifies simple specialization at every rank
in an open region of small interaction.

\begin{proposition}\label{prop:apexnew-ersinc}
Assume the $P_a$ are pairwise distinct and nonzero, and that the
$q_a$ are pairwise distinct modulo the coordinate period lattice.
For each $a=2,\ldots,N$ and sufficiently small nonzero $\eta$ there
is a transverse point of the retained-column incidence scheme near
\[
                  z=q_a-q_1,\qquad \lambda=P_a^{-1}.
\]
These points lift locally to the family at small $\omega$. If the
nearby fibers with both elliptic parameters present have the finite length $N-1$, these lifts
account for every point in those fibers.
\end{proposition}
\begin{proof}
Fix $a$. At $z_a=q_a-q_1$ the factor $\det\Xi(z_a)$ is nonzero.
Set $S(z)=\Xi(z)^{-1}\partial_z\Xi(z)$ and
$D_P=\operatorname{diag}(P_b)$. The normalized pencil is
\[
 I-\lambda D_P+N\eta\lambda S(z)D_P+O(\eta^2).
\]
Normalize $u_a=1$ and impose $u_1=0$. In the rows indexed by
$b\ne1,a$, the coefficients of the other $u_b$ form an invertible
block at $\eta=0$, $\lambda=P_a^{-1}$. Eliminate these unknowns.
The $a$th row then solves for $\lambda=P_a^{-1}+O(\eta)$ by the
implicit function theorem. After these substitutions the remaining
first-row equation is $N\eta S_{1a}(z)+O(\eta^2)=0$.

To find its zeros, replace the first column of $\Xi(z)$ by
$\Xi_{\cdot a}(z+\delta)$ and differentiate the determinant at
$\delta=0$. In the general theta determinant the center factor
is $\theta(z-\sum q_b)$ and each pair contributes its theta
difference. The replacement changes $q_1$ to $q_a-\delta/N$.
The duplicated pair supplies a simple zero in $\delta$, all the
other pair factors are nonzero, and the center factor at zero is
$\theta(z-q_a+q_1)$. Cramer's rule gives
\[
       S_{1a}(z)=c_{1a}\,\frac{\theta(z-q_a+q_1)}
                                     {\theta(z)},\qquad c_{1a}\ne0 .
\]
Divide the first-row equation by $N\eta$. Its continued value at
zero has a simple zero at $z_a$. Applying the implicit function
theorem again constructs the asserted point. For $\eta\ne0$ its
two local incidence equations have full-rank Jacobian and generate
the maximal-minor ideal by the same pivot elimination. Holomorphy of
the entries of $\mathbf W$ in $\omega$ therefore lifts each point for small
$\omega$. The $P_a$ separate the points already at zero step, and
the finite-fiber length gives the last assertion.
\end{proof}

There is a useful check for points escaping the regular $\det\Xi$
frame in the special pencil. In the natural ruled compactification of
the $\lambda$-chart over the coordinate elliptic curve the two boundary
points of each $\mathbb P^1$ fiber have retained matrices
$\Xi(z)^C$ and $\Xi(z-N\eta)^CD_P^C$ in homogeneous frames. For
each $z$ the $N-1$ columns of either matrix have full rank. Indeed one
may adjoin a fresh theta column with freely chosen position. There
are only finitely many forbidden positions modulo the period lattice,
since one must avoid the retained positions and the additional zero
of the center factor. This observation also explains why a pole of
$\Xi^{-1}$ alone cannot represent an extra retained-column zero.

At finite $\lambda$, the same trick gives local frames even at $z=0$.
Replace the unused first column of $\Xi(z)$ by a fresh theta column
so that the resulting reference matrix is invertible near a chosen
$z$. At $\eta=0$ the retained pencil columns in this frame are
$(1-\lambda P_b)e_b$, $b\ge2$. Therefore a retained rank drop has
$\lambda=P_a^{-1}$ for a unique retained color. The first derivative in
the missing direction is again proportional to $\theta(z-q_a+q_1)$.
Its denominator is now the nonvanishing reference determinant.
The numerator uses the retained configuration before adjoining the fresh
column. Thus the local divided equation can vanish at zero coupling
only at $z=q_a-q_1$. Compactness of the ruled surface and the preceding
local analysis exclude further retained points in this compactified
pencil for sufficiently small nonzero coupling. In this compactification,
$z\mapsto z+\tau$ acts by $\lambda\mapsto t^{-1}\lambda$, as follows
by shifting the row characteristic of $\Xi$. The chosen boundary
normalizations are $\lambda=0$ and $\lambda=\infty$.

\input{sections/dell-parabolic-limits}

\subsubsection{Commutation of the position and momentum degenerations on marked matrix charts}
\label{sec:apexnew-square}
Keep the ordered positions, momenta and coupling fixed, including their
additive lifts. Set $x=e^{\pi i\tau}$ and write $c=0$ or $1/2$ for the
fixed or half-period frame of Proposition~\ref{prop:apexnew-rows}.
The square in question is $1\to\{2,3\}\to5$.

\begin{proposition}\label{prop:apexnew-square}
In each of the two normalized frames the full matrix, all its minors, and
their derivatives on finite coordinate charts extend holomorphically
to a bidisc with coordinates $(x,\omega)$ centered at $(0,0)$. In the
half-period chart the value there is the tRS pencil
\[
 \mathbf W^{\rm neck}_{00}(v)=V-vTV D_P,\qquad V_{ja}=\xi_a^j,\quad
 T_{jj}=t^j,\quad D_P=\operatorname{diag}(P_a),\quad 0\le j<N.
\]
For distinct $\xi_a$, its ordinary Lax matrix in this gauge has entries
\[
 L=V^{-1}TV D_P,\qquad
 L_{ab}=P_b\prod_{d\ne a}\frac{t\xi_b-\xi_d}{\xi_a-\xi_d}.
\]
Write $D_0(v)=\det(V-vTV D_P)$. The fixed-chart value has the same
first $N-1$ rows and has determinant $D_0(v)-Z D_0(v/t)$.
In particular either order of the two limits gives the same ordered
ambient flag evaluations wherever their limiting ranks are the expected
ones.
\end{proposition}
\begin{proof}
After the common row and column normalizations, an individual
$(k,n)$ term carries the factor
\[
 x^{d_j(k)}\omega^{e(n)},\qquad
 d_j(k)=Nk^2+(N-2j-2+2c)k,\qquad e(n)=n(n-1)/2.
\]
Both exponents are nonnegative integers, including when $N$ is odd.
On compact subsets of $0<|Z|,|v|,|P_a|,|\xi_a|,|t|<\infty$, with
chosen lifts, the remaining factor is bounded in modulus by
$\exp(C|kn|+C'(|k|+|n|+1))$. Choose radii $r,s<1$ so small
that $N|\log r|k^2+\tfrac12|\log s|n^2-C|kn|$ is positive
definite. The resulting Gaussian bound, with at most a linear
term in $|k|+|n|$, gives normal convergence on the closed bidisc
of radii $r,s$. Derivatives in the finite coordinates insert polynomial
factors and satisfy the same convergence test. Row scalars removed
before this calculation use fractional powers if expressed in the
original parameter. Choosing lifts, or making the corresponding finite
base change, fixes their values. The normalized series itself has
integral powers of $x,\omega$.

At the origin one retains $n=0,1$ and only the minimizing $k$
enumerated in Proposition~\ref{prop:apexnew-rows}. Since
$\theta_0(u)=1-u$, the neck rows become
$\xi_a^j(1-vt^jP_a)$. The fixed chart adds
$(-1)^N Z\xi_a^{-1}(1-vt^{-1}P_a)$ to its last row.
Evaluation of the Lagrange interpolation polynomials at $t\xi_b$
gives the claimed entries of $V^{-1}TV$. The fixed-chart formula now
follows by the same cyclic row permutation as in the single limit.
\end{proof}

For example, in rank two the neck matrix and its determinant are
\[
 \begin{pmatrix}
  1-vP_1 & 1-vP_2\\
  \xi_1(1-tvP_1) & \xi_2(1-tvP_2)
 \end{pmatrix},\qquad
 \frac{D_0(v)}{\xi_2-\xi_1}
 =1-v\!\left(
 P_1\frac{t\xi_1-\xi_2}{\xi_1-\xi_2}
 +P_2\frac{t\xi_2-\xi_1}{\xi_2-\xi_1}\right)+tP_1P_2 v^2.
\]
At all ranks, expanding this determinant in shifted columns gives
\[
 \frac{D_0(v)}{\det V}=\sum_{I}(-v)^k t^{k(k-1)/2}
 \prod_{i\in I}P_i\prod_{i\in I,\,b\notin I}
 \frac{t\xi_i-\xi_b}{\xi_i-\xi_b},\qquad k=|I|.
\]
The common factor $t^{k(k-1)/2}$ counts pairs inside $I$.
In the fixed chart divide $D_0(v)-Z D_0(v/t)$ by
$(1-Z)\det V$ to obtain the limit of $\det\mathbf W/\det\Xi$ for $Z\ne1$.
Each $k$th coefficient acquires $(1-Zt^{-k})/(1-Z)$. Indeed, on the
eRS route the theta quotient in the spectral variable tends to
$t^{k/2}(1-Zt^{-k})/(1-Z)$, and the $k(N-k)$ interaction ratios
contribute $t^{-k(N-k)/2}$ times their multiplicative forms. Using
$v=t^{1-N/2}\lambda$ gives precisely the coefficient above, including
the center power. The rank-two formulas thus also fix the common spectral
and momentum conventions.

One can specialize the incidence equations over the same bidisc.
Define $A_0,U_0,V_0$ by substituting $\theta_0(u)=1-u$ into the
three retained determinants of Section~\ref{sec:apexnew-graph}.
Suppose $A_0$ has degree $N-1$ with $N-1$ distinct nonzero roots
$v_b$, and $A_0(tv_b)A_0(v_b/t)\ne0$. The first $N-2$ retained
rows have an invertible pivot minor at each root. The fixed-chart
corner points and their equations are
\[
 (v_b,Z_b),\qquad Z_b=(-1)^{N+1}V_0(v_b)/U_0(v_b),\qquad
 A_0(v_b)=0,\quad D_0(v_b)=Z_bD_0(v_b/t).
\]
The Jacobian of the two pivot equations in $(v,Z)$ is invertible
because $A_0'(v_b)U_0(v_b)\ne0$. The two-parameter implicit
function theorem extends each point to one holomorphic local section
of the full minor ideal over a common bidisc. Hence either order
of specialization gives the same marked points, including their
reduced local scheme structures. For example $v_b=P_2^{-1}$ and
$Z_b=t\xi_2^2$ in rank two on the centered slice. The hypotheses
hold for distinct generic momenta and positions and $t$ sufficiently
close to, but different from, one. Where the nearby fiber has length $N-1$, these disjoint sections account
for its full length.
No assertion about the flatness of an arbitrary compactified family
at its boundary is needed for this conclusion.

There is also local sheaf compatibility on the fixed chart. Suppose
that the full matrix at a point of its corner determinant curve has
rank $N-1$ and that this curve is smooth there. Invert an
$(N-1)$-minor to reduce the joint matrix to an identity block and
one scalar defining the relative determinant curve up to a unit.
On that relative curve its cokernel is locally free of rank one.
Specializing this line and the matrix in either order gives the same
local cokernel. Where $D_0(v/t)\ne0$ the limiting curve is the graph
$Z=D_0(v)/D_0(v/t)$.

\subsubsection{Gluing the eigenline at the coordinate node}
Assume additionally that the roots $b_1,\ldots,b_N$ of $D_0(v)$
are simple, nonzero and disjoint from their $t$-translates. The
graph compactifies to a copy of $\mathbb P^1_v$, with $Z=0$
at $b_i$ and $Z=\infty$ at $tb_i$. In the ruled compactification
with the momentum coordinate glued as $v\mapsto v/t$, the nodal
spectral curve thus identifies $tb_i$ with $b_i$. This gives a
rational normalization and arithmetic genus $N$.

Write $F(Z,v)$ for the normalized fixed-chart matrix before taking
either limit. Write $S(Z)=\operatorname{diag}(1,\ldots,1,Z^{-1})$.
Define the signed cyclic shift
\[
 J(r_0,\ldots,r_{N-1})=(r_1,\ldots,r_{N-1},(-1)^N r_0),
 \qquad D_\xi=\operatorname{diag}(\xi_a).
\]
With the same additive lifts, the exact coordinate transition is
\begin{equation}
 F(x^2 Z,v/t)=J^{-1}S(Z)F(Z,v)D_\xi.
 \label{eq:apexnew-node}
\end{equation}
Indeed, increasing $z$ by $\tau$ completes a square in the
characteristic theta row with $m\mapsto m+1/N$. This sends $j$
to $j-1$ cyclically and introduces
$e^{-\pi i\tau/N-2\pi i(z+\beta)/N}\xi_a t^n$
in the $n$th Fourier term. The $t^n$ cancels against the change
of $v$. Dividing by the two row scalars of
Proposition~\ref{prop:apexnew-rows} cancels the common exponential
for $j=1,\ldots,N-1$. At $j=0$ the integer difference between
$\alpha_{N-1}$ and $\alpha_0+1/N$ leaves $(-1)^N Z^{-1}$.

Let $F_0(v)$ and $F_\infty(v)$ be the corner matrix evaluated,
respectively, at $Z=0$ and, in the $S(Z)$ frame, at $Z=\infty$.
Then $F_\infty(tv)=JF_0(v)D_\xi^{-1}$ directly from the rows.
Consequently the right kernel over $tb_i$ is glued to the right
kernel over $b_i$ by $D_\xi^{-1}$. The cokernel fibers in the indicated
target frames are glued by the map induced by $J^{-1}$. This
computes the nodal maps in the ambient characteristic presentation.
It also distinguishes right kernel from cokernel when identifying
a spectral line with a Baker-Akhiezer sheaf.

There is an intrinsic check using the right eigenline $\mathcal K$.
Extend the linear pencil homogeneously in $v$ with its input frame
constant in $v$. Let $E_1$ be the input first-coordinate line on
the nodal coordinate curve, with transition $\xi_1^{-1}$ from
$Z=\infty$ to $Z=0$, and let $\pi$ denote the coordinate projection.
Suppose the retained points avoid both branches of every node.
The first projection gives a section of
$\operatorname{Hom}(\mathcal K,\pi^*E_1)$.
Its zeros on the finite chart are exactly the simple retained points.
At $v=0$ the first $N-1$ retained rows form a Vandermonde, and at
$v=\infty$ their leading coefficients form a nonsingular scaled
Vandermonde. Thus the projection has no additional zero there.
The graph is smooth before identifying nodes, and the simple spectral
branches at the endpoints have corank one. These statements also follow
from the nonzero first derivative of the local determinant, since a
matrix of corank at least two has zero adjugate. Therefore on the
described nodal curve
\[
       \mathcal K\simeq\pi^*E_1(-D_{\rm mark}),\qquad
       D_{\rm mark}=\sum_{b=1}^{N-1} (v_b,Z_b).
\]
This computes a degree $1-N$ right eigenline, including the inherited
central scalar in the chosen frame.

\subsubsection{The pushforward spectral line and inversion of the nodal Abel map}
The right eigenline now determines the spectral module for the ordinary
Lax matrix. Let $B$ be the nodal coordinate curve, $C$ the just-described
nodal spectral cover, and $E=\bigoplus_a E_a$ the degree-zero input
bundle. Work with an integral curve and a finite flat Gorenstein
map $\pi:C\to B$ of degree $N$, unramified on each branch at the
paired nodes. Use the right kernel as a line subbundle of $\pi^*E$,
as ensured by the corank-one charts above. At a general coordinate
point require an invertible unshifted coefficient in the pencil and
distinct eigenvalues. Then the spectral line for the pushforward
convention is
\begin{equation}
  \mathcal M=\mathcal K\otimes\omega_{C/B},\qquad
  \pi_*\mathcal M\simeq E.
  \label{eq:apexnew-push}
\end{equation}
Indeed the dual eigenline inclusion induces
$E^\vee\to\pi_*\mathcal K^\vee$ by evaluation. Over a general point
the distinct right eigenvectors form a basis, hence this map is an
isomorphism there. The target is locally free by finite flatness.
Its Euler characteristic is $\deg\mathcal K^\vee+1-p_a(C)=0$,
so it has degree zero on $B$, whose arithmetic genus is one. The
nonzero determinant of the map is a section of a degree-zero line.
Its zero scheme would be an effective Cartier divisor of positive
degree, so the determinant is a unit everywhere. The isomorphism
intertwines the transpose Lax field with multiplication on the
spectral cover on a dense open, hence as meromorphic fields.
Dualizing and using finite duality for $\pi$ gives
\eqref{eq:apexnew-push} with eigenvalue $\lambda^{-1}=t^{1-N/2}/v$.
The same argument applies on a smooth genus-$N$ eRS cover of the
elliptic base where the eigenline extends as a subbundle and its
projection has precisely the $N-1$ simple marks. At a nonordinary
crossing the chosen saturated extension and its degree would first
need to be determined. The degree of $\mathcal M$ here is $N-1$.

On the nodal model both this line and the Abel inversion have finite
formulas. In the standard affine trivializations of the pullbacks
$\mathcal O_{\mathbb P^1}(d)$, denote by $g_i$ a line's scalar
transition, so that a polynomial section satisfies
$f(b_i)=g_i f(tb_i)$. Set
\[
 m(v)=\prod_{j=1}^{N-1}(v-v_j),\qquad
 h(v)=\prod_{i=1}^N(v-b_i)(v-tb_i).
\]
The projection to $E_1$ is multiplication by $m$ in these frames.
Hence $g_i^{\mathcal K}=\xi_1^{-1}m(tb_i)/m(b_i)$.
The dualizing generator on the base is $dZ/Z$. On the normalization
of $C$, differentials regular in the dualizing sheaf can be written
$f(v)\,dv/h(v)$, with opposite residues on the branches of each node.
Consequently
\[
 g_i^{\omega_{C/B}}=-h'(b_i)/h'(tb_i),\qquad
 g_i^{\mathcal M}=-\xi_1^{-1}
       \frac{m(tb_i)h'(b_i)}{m(b_i)h'(tb_i)} .
\]
This specifies the nodal spectral line on the chosen affine frames.
Let the auxiliary line have specified transitions $g_i^{\mathcal M_0}$
in the same frames and degree $N-1$. For the pole of the ordinary
eigenvalue take $P_+$ over $v=0,Z=1$. The gluing for $\mathcal O(P_+)$
has scalar $b_i/(tb_i)=t^{-1}$, as follows by writing a section locally
as $f(v)/v$. The normalized Abel section
$p(v)=\sum_{j=0}^N c_j v^j$ of
$\mathcal M_0(NP_+)\otimes\mathcal M^{-1}$ therefore solves
\begin{equation}
 \sum_{j=0}^N \big[b_i^j-\gamma_i(tb_i)^j\big]c_j=0,
 \quad
 \gamma_i=t^{-N}g_i^{\mathcal M_0}/g_i^{\mathcal M},
 \qquad 1\le i\le N .
 \label{eq:apexnew-abelnodal}
\end{equation}
On the rank-$N$ chart this system has one projective solution.
If its degree is $N$, with simple roots away from nodes and the
pole, those $N$ roots are the required evaluation points of
$D_{\rm BA}$. The finite equations also identify loss of uniqueness
or collision at the boundary of this chart. The marked polynomial
$m$ has degree $N-1$. Its role is to determine the eigenline
transitions entering the linear system; its zeros do not supply
the $N$ independent evaluation columns.

The source Baker-Akhiezer section itself has a nodal interpolation
formula. Put ${\mathsf x}=e^{2\pi i x_{\rm BA}}$ for its additive argument,
and keep the letter $v$ for the coordinate on the spectral curve.
On the nodal coordinate base the flat line
$\mathcal O([{\mathsf x}]-[1])$ has gluing ${\mathsf x}$ in the rational frame
$(Z-1)/(Z-{\mathsf x})$. Thus the degree-$N$ numerator $p_{\mathsf x}(v)$ of the
source section of
$\mathcal M_0(P_+)\otimes\pi^*\mathcal O([{\mathsf x}]-[1])$ satisfies
\[
 p_{\mathsf x}(b_i)={\mathsf x}t^{-1}g_i^{\mathcal M_0}p_{\mathsf x}(tb_i),\qquad
 p_{\mathsf x}(0)=1
\]
in pole frames with unit leading coefficient, whenever both this
linear system and the normalization are regular. Up to the nonzero
scalar and period factors fixed by those frames, the rows are
$v^{-j}p_{{\mathsf x}/t^j}(v)$. Their node multipliers agree, since
$v^{-j}$ has multiplier $t^j$. They have successively increasing
pole order at $v=0$ when regarded as sections in the common
meromorphic frame. Evaluation at the $N$ roots of
\eqref{eq:apexnew-abelnodal} now gives explicit entries of the
nodal Wronskian. For instance for $N=2$ one solves a $2\times2$
system twice, for ${\mathsf x}$ and ${\mathsf x}/t$, after fixing the constant term.
Writing the two Abel roots $u_1,u_2$, the determinant in these
frames is proportional to
\[
 p_{\mathsf x}(u_1)u_2^{-1}p_{{\mathsf x}/t}(u_2)
 -p_{\mathsf x}(u_2)u_1^{-1}p_{{\mathsf x}/t}(u_1).
\]
The remaining identification must match the two polarizations and
their auxiliary data. The Baker-Akhiezer rows vary with ${\mathsf x}$ and
have column characters proportional to $u_a^{-1}$, while the
cyclic rows of Proposition~\ref{prop:apexnew-square} vary with $v$
and have characters $\xi_a$. An identification of flags at oval~5
has to intertwine these markings and every proper minor, with the
same boundary characters. The pushforward and the two linear systems
fix the inputs to that comparison. The classical characteristic
coefficients already agree by Proposition~\ref{prop:apexnew-square}.
\subsubsection{The common trigonometric Ruijsenaars current}\label{sec:dell-common-current}
The two independent elliptic degenerations can be computed on a single object.
Set $x_i=e^{2\pi i q_i}$, $w=\omega$, and let $y_i$ be the commuting
classical shift symbols in the multiplicative frame. Keep $p=e^{2\pi i\tau}$
and $t=e^{2\pi i\eta}$ as above.
With $\theta_p(u)=\sum_{n\in\mathbb Z}(-u)^n p^{n(n-1)/2}$, so
$\theta_0(u)=1-u$, divide the classical
KS current \cite{KS} by its coordinate Vandermonde and write
\[
 J_{p,w}(z)=\sum_{n\in\mathbb Z^N}(-z)^{\sum_i n_i}
 w^{\sum_i n_i(n_i-1)/2}\,
 \prod_{i<j}
 \frac{\theta_p(t^{n_i-n_j}x_i/x_j)}{\theta_p(x_i/x_j)}
 \prod_i y_i^{n_i}.
\]
This normalization suffices for the following coefficient calculation.
For each fixed power of $w$ only finitely many $n$ occur, since
$n(n-1)/2$ is nonnegative for $n\in\mathbb Z$ and increases
quadratically at either end. On the regular locus $x_i\ne x_j$ the
coefficient is regular at $p=0$. Setting $w=0$ restricts $n_i$ to
$\{0,1\}$ and gives the eRS subset current (up to the choice of momentum
frame). Setting $p=0$ first gives the trigonometric-coordinate
degeneration of the KS current. Write $e_i$ for the $i$th coordinate vector
and $e_I=\sum_{i\in I}e_i$. The common corner reached in either order is
\[
 J_{0,0}(z)=\sum_{I\subseteq\{1,\ldots,N\}}(-z)^{|I|}
 \prod_{i\in I} y_i
 \prod_{i<j}\frac{1-t^{(e_I)_i-(e_I)_j}x_i/x_j}
                       {1-x_i/x_j}.
\]
For a pair with $i\notin I,j\in I$, reversal of the ratio contributes
$t^{-1}$ relative to the oriented RS factor
$(1-tx_j/x_i)/(1-x_j/x_i)$. Setting $y_i=t^{i-1}Y_i$ therefore leaves
the single scalar $t^{k(k-1)/2}$ at $k=|I|$, giving the usual
trigonometric RS subset sums in the $Y_i$. This proves equality of the two specializations for the normalized symbol. Propositions~\ref{prop:apexnew-rows} and~\ref{prop:apexnew-square}
give the corresponding boundary values of the marked rows.

\subsection{Quantum DELL and the affine Laumon eigenvalue problem}
\label{sec:quantum-1}
The marked surface oper determines a classical Hamiltonian level. In
the quantum problem, the double-elliptic current contains shifts of
arbitrarily large order, and even its zero mode is a difference operator
that must be inverted to define the Hamiltonians. We prove commutativity
one order at a time in the momentum elliptic parameter. For a commutator
with the first Hamiltonian, we bound the poles of each possible shift
coefficient on the elliptic curve of quantum shifts. Commutativity in lower
rank forces a zero of higher order than the total pole order, so the
coefficient vanishes. The simple spectrum of the first Macdonald operator
then gives commutativity for every pair. To identify the joint wave, we
use exchanges of neighboring framings and theta identities to prove the
eigenvalue equations for the stationary affine Laumon series when the
coupling is a negative integral power of the quantum shift. Interpolation
in the coupling then gives the normalized formal
wave at generic parameters in the full-flag chamber.

Let $Q=q_{\rm s}$ be the quantum shift. In the position representation
$T_a$ replaces $x_a$ by $Qx_a$ and fixes the other coordinates. Thus $T_ax_b=Q^{\delta_{ab}}x_bT_a$.
The deformation parameters are the interaction $t$ and the elliptic
parameters $p$ and $\omega$ for the positions and momenta, respectively.
It is convenient to use the Fourier normalization
$\Theta_s(v)=\sum_{k\in\mathbb Z}(-v)^k s^{k(k-1)/2}$, so that
$\Theta_0(v)=1-v$. A constant factor in this theta function cancels in
every position quotient below. For $n=(n_1,\ldots,n_N)$ put $d(n)=\sum_a n_a(n_a-1)/2$
and $|n|=\sum_a n_a$. Write $T^n=\prod_aT_a^{n_a}$. The current is
\begin{align}
 \mathcal D_{p,\omega}(z)
 &=\sum_{n\in\mathbb Z^N}(-z)^{|n|}
 \omega^{d(n)}
 \prod_{a<b}\frac{t^{n_b}\Theta_p(t^{n_a-n_b}x_a/x_b)}
                       {\Theta_p(x_a/x_b)}
 \,T_1^{n_1}\cdots T_N^{n_N}
 =\sum_{r\in\mathbb Z}(-z)^r D_r .\label{eq:qup-dell-current}
\end{align}
Denote the product over pairs $a<b$ by $F(n;x)$. To compare with \cite[(3.2)--(3.3), version 3]{KS}, write
$\widehat{\mathcal O}(z)=\sum_r z^r\widehat{\mathcal O}_r$ for the KS current.
Fix square roots and let
$\vartheta_p(X)=X^{-1/2}\Theta_p(X)$ and
$V_{\rm odd}(x)=\prod_{a<b}\vartheta_p(x_a/x_b)$.
The parameter in this theta series is $p$ itself. The KS momentum
parameter and shift are $\omega$ and $q_{\rm s}$. Dividing a KS summand
on the left by $V_{\rm odd}$ leaves the power $t^{-(n_a-n_b)/2}$
per pair. Replacing this by $t^{n_b}$ multiplies a mode of degree $r$
by $t^{(N-1)r/2}$. Thus in the monic frame
\begin{equation}
 \mathcal D_{p,\omega}(z)
   =V_{\rm odd}^{-1}\widehat{\mathcal O}(t^{(N-1)/2}z),\qquad
 D_r=(-1)^r t^{(N-1)r/2}V_{\rm odd}^{-1}\widehat{\mathcal O}_r .
 \label{eq:qup-dell-gauge}
\end{equation}
The factor $V_{\rm odd}^{-1}$ acts by left multiplication and cancels
between the two sides of the eigenvalue pencil. The wavefunction and
its central shift character are unchanged.

At each power of $\omega$ the sum is finite, and $D_0=1+O(\omega)$
off the collision divisors. Fix the character $\chi_{\rm KS}$ of the
central shift $T_{\rm tot}=\prod_a T_a$ and ordered Coulomb characters
$a=(a_1,\ldots,a_N)$. The full-flag chamber wave is a leading character
times a formal series in $x_i/x_{i+1}$ for $i<N$ and $px_N/x_1$.
Their product $p$ records one turn of the affine flag. Write $\mathcal Z_a$
for the stationary wave obtained from the full-flag affine Laumon elliptic
genus \cite[\S8]{LaumonELS}. Divide its fixed-point series at nonzero
$\epsilon_2$ by the bulk partition function, normalize the degree-zero
term, and take $\epsilon_2\to0$.

In joint work with Shakirov we conjectured that, in this chamber and
at fixed central character, $\mathcal Z_a$ is a joint wave with a
position-independent scalar current \cite[Conjecture~1.2]{KS}.
Translating every $n_a$ by one gives
$D_{r+N}=\omega^r t^{N(N-1)/2}D_rT_{\rm tot}$.
The spectral problem is therefore determined by the $N-1$ ratios
\begin{equation}
 D_r\Psi=E_rD_0\Psi,\qquad
 H_r=D_0^{-1}D_r,\qquad 1\le r<N .
 \label{eq:qup-dell-pencil}
\end{equation}
\begin{theorem}\label{thm:dell-full-quantum}
For every $N$ and generic independent $Q,t$, the
left-normalized Hamiltonians of \eqref{eq:qup-dell-pencil} satisfy
\[
 [H_r,H_s]=0,\qquad 1\le r,s<N .
\]
This is an identity of difference operators on the position cover,
coefficientwise in $\omega$ and meromorphic in the positions and in
$p$ for $0<|p|<1$. It extends to $p=0$ at regular positions.
The normalized currents at any two spectral arguments consequently
commute in the same formal expansion.
\end{theorem}
\begin{theorem}\label{thm:dell-all-rank-laumon}
In the full-flag cyclic chamber with central character $\chi_{\rm KS}$,
the normalized stationary affine Laumon elliptic genus satisfies
$\mathcal D_{p,\omega}(z)\mathcal Z_a=\mathcal E_a(z)D_0\mathcal Z_a$
with position-independent $\mathcal E_a(z)$. This holds in every rank at
generic framing and generic $Q,t$, coefficientwise in both elliptic parameters.
It is the unique formal chamber wave with the prescribed leading
character once the position-constant term of the relative series is
normalized to one.
It satisfies the same pencil at each \(t=Q^{-r}\), \(r\ge1\),
for generic framing and \(Q\).
\end{theorem}
In the proof of Theorem~\ref{proof:dell-full-quantum}, consider
$[H_1,H_s]$ with $2\le s<N$ at the first possible nonzero order in
$\omega$. Reduction to smaller ranks forces a zero of order at least
$N-1$ at $Q=t$. A shift with a doubled entry has at most $N-s$ simple
moving poles, so its coefficient vanishes. The remaining shifts have
no moving poles and vanish by the same count. The simple spectrum of
the first Macdonald operator then gives commutativity for every pair.

For Theorem~\ref{proof:dell-all-rank-laumon} the common input is the
stationary quotient at $\omega=0$ (Theorem~\ref{thm:ers-laumon-stationary}).
Proposition~\ref{prop:dell-stationary-elliptic-genus} extends regularity
coefficientwise in $\omega$. At $t=Q^{-r}$, $r\ge1$, the frozen rows
give the two-particle moments
(Proposition~\ref{prop:dell-integer-frozen-moments}) and the pencil
(Theorem~\ref{thm:dell-rank-two-laumon}). In higher rank the adjacent
framing exchanges and the current obey matching moment identities
(Proposition~\ref{prop:dell-affine-laumon-reflections} and
Lemma~\ref{lem:dell-many-cleared-slice-moments}). After induction on
the degrees we clear the scalar current and interpolate coefficientwise
in $Q/t$. Throughout this step we hold the vacuum characters fixed as
$t$ varies through $Q^{-r}$.

All inverses here may be read as formal series. To compare the symbol
of \eqref{eq:qup-dell-current} with the surface determinant of
Section~\ref{sec:dell-classical-current}, use $x_a=e^{2\pi i q_a}$
and replace $T_a$ by $P_a$. Choose $t^{1/2}=e^{\pi i\eta}$.
The triple product writes the additive odd theta as
$\theta(v)=C(p)e^{-\pi i v}\Theta_p(e^{2\pi i v})$. For the pair
$a<b$, the odd-theta quotient at mode $n$ thus carries the factor
$t^{-(n_a-n_b)/2}$ times the multiplicative theta quotient. The
monic coefficient in \eqref{eq:qup-dell-current} carries
$t^{n_b}$ instead. The product of their ratios is
\[
 \prod_{a<b}t^{(n_a+n_b)/2}=t^{(N-1)|n|/2}.
\]
Write $z_{\rm surf}$ for the additive spectral coordinate of the
surface determinant and $z$ for the argument of the quantum current.
With $O_r$ as in Section~\ref{sec:dell-classical-current}, the
mode-by-mode comparison is
\begin{align}
 \operatorname{symb}D_r
 &=t^{r(N-1)/2}O_r,&
 \operatorname{symb}H_r
 &=t^{r(N-1)/2}\frac{O_r}{O_0},\nonumber\\
 \frac{\det\mathbf W(z_{\rm surf},\lambda)}{\det\Xi(z_{\rm surf})}
 &=\sum_{r\in\mathbb Z}(-z)^r
   \frac{\theta(z_{\rm surf}-r\eta)}{\theta(z_{\rm surf})}
   \operatorname{symb}D_r,&
 \lambda&=t^{(N-1)/2}z .
 \label{eq:qup-dell-symbol}
\end{align}
At $q_{\rm s}=e^\hbar$ with $p,\omega,t$ fixed, the term of order
$\hbar$ in $[H_r,H_s]=0$ gives
$\{O_r/O_0,O_s/O_0\}=0$ on the regular chart $O_0\ne0$ by
\eqref{eq:qup-dell-symbol}, since the powers of $t$ are constant on
phase space. The theta quotient in
\eqref{eq:qup-dell-symbol} supplies the additional surface dependence
of the characteristic determinant in \cite[(2.26)--(2.29)]{GZ}.
Grekov derives elliptic Lax matrices from instanton observables
\cite{LaumonGrekov}.

\subsubsection{The formal spectrum, the Laumon series, and analytic boundary conditions}
\label{sec:dell-spectral-questions}
A partition fixes the initial Macdonald eigenline. A generic framing
instead specifies the leading character of a chamber series. We explain
how these data enter the formal problem and what further conditions
an analytic wave must satisfy.

\paragraph{Does a formal joint wave exist?}
Take generic $Q,t$. For every dominant integral
weight $\lambda=(\lambda_1,\ldots,\lambda_N)$, the proof of
Theorem~\ref{proof:dell-full-quantum} constructs a joint eigenline
over formal series in $(p,\omega)$ with initial vector the Macdonald
polynomial $P_\lambda(x;Q,t)$, allowing a determinant power for a
Laurent weight. Each coefficient is a symmetric Laurent polynomial of
degree $|\lambda|$, so $T_{\rm tot}$ acts by $Q^{|\lambda|}$.
The eigenvalue of $H_1$ at $p=\omega=0$ is
$\sum_i t^{N-i}Q^{\lambda_i}$. Its simplicity determines a unique
formal wave when the coefficient of the initial Macdonald vector is
fixed to one. Commutativity makes this wave a joint eigenvector.

At $p=0$ the Pieri branching of Theorem~\ref{thm:dual-all-rank-pieri}
gives its entire spectral current. For a Laurent series in $z$, $[z^r]$
extracts the coefficient of $z^r$. In particular, $[z^0]$ extracts the
constant term. With $s_i=t^{N-i}Q^{\lambda_i}$,
the left normalization in \eqref{eq:qup-dell-pencil} gives
\[
 \sum_{r\in\mathbb Z}(-z)^r E_r(\lambda;0,\omega)
   =
 \frac{\displaystyle\prod_{i=1}^N\Theta_\omega(zs_i)}
      {\displaystyle[z^0]\prod_{i=1}^N\Theta_\omega(zs_i)} .
\]
Thus $E_0=1$, and at $\omega=0$ the eigenvalues for $0\le r\le N$
reduce to $e_r(s_1,\ldots,s_N)$.

\paragraph{Does the geometric series give the joint wave?}
To compare the chamber wave of Theorem~\ref{thm:dell-all-rank-laumon}
with a partition $\lambda$ one must specify the order of the
flag. With $\ell_i=\lambda_{N+1-i}$, $q_1=Q$ and $Q_m=Q/t$,
the specialized framing weights are proportional to $Q^{-\ell_i}t^{N-i}$
\cite[\S4.5, version 3]{KS}. At generic framing the leading chamber
character need not be an integral weight. The formal Macdonald
construction above applies to the integral-weight sector.

Proposition~\ref{prop:dell-stationary-elliptic-genus} proves that
the stationary limit exists coefficientwise at generic framing and
coupling. Bulk normalization and position-constant normalization give
the same eigenline.
Writing $\mathcal E_a(z)=\sum_r(-z)^r E_r(a;p,\omega)$, the chamber
energies have expansions $E_r(a;p,\omega)=\sum_{j,k\ge0}
p^j\omega^k E_{r;jk}(a)$. If $\lambda_r^{\rm KS}$ is the coefficient
of $z^r$ in the normalized KS eigenvalue, \eqref{eq:qup-dell-gauge}
gives $E_r=(-1)^r t^{(N-1)r/2}\lambda_r^{\rm KS}$ and
$E_N=t^{\binom N2}\chi_{\rm KS}$. The two boundary series are
described in Sections~\ref{sec:quantum-2} and~\ref{sec:quantum-3}.

At $t=Q^{-r}$, fixing all rows outside one color gives a finite family
of theta identities and a reflection exchanging the adjacent framings.
These identities determine the cleared current on each slice of cyclic
degrees. Interpolation in the coupling gives the generic result.
For two particles, the normalization $\operatorname{CT}_y f=1$ also
identifies the elliptic genus with the residue wave of
Proposition~\ref{prop:dell-folded-wilson}. In this rank the bulk elliptic
$qq$-character gives the energy explicitly, and its folded residues give
the individual wave coefficients.

\paragraph{Which waves satisfy analytic boundary conditions?}
For fixed elliptic parameters, a spectral problem on the position
curve must prescribe the period multipliers and the allowed poles of
the wave. A Hilbert space realization also requires a domain for
the difference operators and a norm. The character of $T_{\rm tot}$
fixes the simultaneous quantum translation and does not determine
the individual period multipliers. For example, the equal-shift
formula in Section~\ref{sec:dell-equal-shift} gives explicit
meromorphic waves on the position cover whose multipliers and poles
can be tested against a chosen boundary condition. For generic
coupling we have formal eigenlines. Their convergence, the selection
by prescribed analytic boundary conditions, and completeness in a
chosen domain remain separate questions.

For comparison with the two elliptic boundaries, at $\omega=0$ only
subset shifts survive, giving the ordinary elliptic Ruijsenaars modes
of Section~\ref{sec:oval3}. At $p=0$ the normalized energies are
the Pieri eigenvalues above. Scaling the coupling as well gives the
double Inozemtsev limits of \cite{QUpInoz}. At fixed $p$, write a superscript $(j)$
for the coefficient of $\omega^j$. Taking the first coefficient of
\eqref{eq:qup-dell-pencil} gives
\begin{equation}\label{eq:dell-pencil-first-variation}
 (D_r^{(0)}-E_r^{(0)})\Psi^{(1)}
   =(E_r^{(1)}+E_r^{(0)}D_0^{(1)}-D_r^{(1)})\Psi^{(0)} .
\end{equation}
The term $E_r^{(0)}D_0^{(1)}$ is the contribution of the zero mode.
The coefficient of $p$ gives the mixed $p\omega$ identity, in particular
for the stationary wave of Theorem~\ref{thm:dell-all-rank-laumon}.

\input{sections/quantum-dell-schur}
\input{sections/quantum-dell-laumon-special}

At resonant framing the order of specialization matters. For $N=2$ and
$p=0$, removing the leading monomial from the generic $t=Q$ wave gives
$(1-x_1/x_2)^{-1}$. If one first imposes $a_1/a_2=tQ^J$ with
$J\ge0$, the series terminates and its $t\to Q$ limit is
$\sum_{k=0}^J(x_1/x_2)^k$ \cite[(4.17)]{KS}.

\input{sections/quantum-dell-deformation}

\input{sections/dell-shift-quasiperiod}
\input{sections/quantum-dell-full-commutativity}

The ancillary files give independent low-order commutator calculations
and exact specializations of the current.

\input{sections/dell-elliptic-laumon}
\input{sections/dell-elliptic-chamber-two}
\input{sections/dell-rank-two-spectral-pencil}

\subsubsection{Integer-coupling identities for the two-particle Laumon wave}
\label{sec:dell-integer-wave-proof}
At integer coupling the two-particle fixed points give identities for
moments and complementary subsets. They determine the rank-two pencil
and, on each pair of neighboring colors, enter the proof in arbitrary
rank. We first establish these identities at $t=Q^{-r}$ for every
$r\ge1$ and then interpolate coefficientwise in $Q/t$.
\input{sections/dell-elliptic-period-wave}
\input{sections/dell-integer-position-wave}

\subsubsection{The full-flag eigenfunction in arbitrary rank}
\label{sec:dell-many-color-wave}
\input{sections/dell-three-color-reflections}
\input{sections/dell-three-color-current}
\input{sections/dell-three-color-pencil}

\subsubsection{The two-particle energies from the bulk observable}
The joint wave determines its spectral current in every rank by
\eqref{eq:dell-N-balanced-current}. For two particles a bulk observable
computes this current independently and gives the normalized wave
coefficients by residues.
\input{sections/dell-folded-wilson}

In higher rank the formal chamber theorem
does not identify the scalar current with an independent bulk
observable. Selection of joint waves by analytic period conditions
also remains open at generic coupling.
It remains to identify the quantum state in the affine Laumon
construction associated to a given marked surface-oper flag and to
determine how that assignment specializes in the two Ruijsenaars limits.

\input{sections/rep-1}
\input{sections/rep-dell-rows}
\input{sections/rep-dell-bernstein}
\input{sections/rep-dell-position}

%% file: sections/dell-parabolic.tex
\subsection{Parabolic modifications on the spectral surface}\label{sec:dell-parabolic}
Penciak describes spin Ruijsenaars-Schneider particles by framed sheaves
on a ruled surface over an elliptic curve \cite{Pen}. In the closing
question of his Berkeley talk \cite{Talk} he suggested extending the
spectral construction to the double-elliptic system. For our oper the
two ingredients are a moving divisor and a modification of a fixed
theta bundle along it. The modification recovers the orbit rows.
A choice of flat quotient then cuts out the retained scheme, including
its multiplicities. This distinguishes the parabolic direction on the
moving curve from the choice of a particle.

Retain the isogeny $\pi:A\to X$ of degree $N\ge2$, the deck generator $\sigma$,
the principal theta line $\mathcal M_A$ and the row convention of
Section~\ref{sec:diamond-dell}. Recall the periods of $X$
\[
  (1,0),\quad(0,1),\quad(\tau,-\eta),\quad(-N\eta,\tau_\omega).
\]
Replace the third generator by $N$ times itself for $A$. Assume the period matrix upstairs has positive definite imaginary part. Write $V=\pi_*\mathcal M_A$, $L=\det V$. Then $L$ has type $(1,N)$, $L^2=2N$ and $\chi(V)=1$.

\par\smallskip\noindent\textbf{Definition.}\enspace
Consider quotients of the fixed bundle $V$ up to isomorphism of the quotient,
\begin{equation}\label{par:quot}
       0\longrightarrow\bar E\xrightarrow{\mathbf W} V
        \longrightarrow i_*G\longrightarrow0 .
\end{equation}
Require an integral Cartier support $i:C\hookrightarrow X$, a torsion-free rank-one $G$ with $\chi(G)=1$, and a locally free $\bar E$ admitting a filtration with flat line quotients. We call the last property homogeneous here. We impose $\det\bar E\simeq\mathcal O_X$ on the centered locus, so $C\in|L|$ there.
Until Section~\ref{sec:dell-quot} we fix the center. Initially take smooth $C$ and distinct flat factors. By a flat line we mean a point of $\operatorname{Pic}^0(X)$ without a choice of connection. At either boundary in Section~\ref{par:family} we use the descended target
on the glued surface. We require transverse intersection with the double
curve and local freeness of $G$ at the resulting nodes.

\par\smallskip\noindent\textbf{Three levels of marking.}\enspace
The quotient object needs no ordering. A flat quotient $\bar E\twoheadrightarrow\bar F_1$ specifies one omitted particle. A complete filtration orders all distinct factors and gives the Miura flag. On $A$ the kernels of the first $k$ projections of $\pi^*\mathbf W$ to the ordered theta summands give the cyclic oper flag of rank $N-k$ wherever the rows have full rank. The starting sheet is fixed independently of the particle ordering.

\subsubsection{Two particles and the pole of the cyclic field}
For $N=2$ the Wronskian maps $\bar E=\bar F_1\oplus\bar F_2$ to $V$, with $\bar F_1\bar F_2=\mathcal O_X$. In local frames on a split neighborhood write
\[
 \mathbf W=\begin{pmatrix}a&b\\c&d\end{pmatrix},\qquad
 f=ad-bc,\qquad C=(f=0).
\]
For a smooth member $C$ of the genus-three pencil, $\mathbf W|_C$ has rank one. Its kernel is a line $\ell\subset\bar E|_C$. Wherever $(a,b)$ is nonzero it is spanned by $(-b,a)$. The second row gives the same line wherever it is nonzero.

\par\smallskip\noindent\textbf{Recovering the retained point.}\enspace
Distinguish the quotient $\bar E\to\bar F_1$. Projection of $\ell$ to this quotient vanishes precisely when the second column vanishes. More precisely, if $a$ is a unit, $(b,d)=(f,b)$, while if $c$ is a unit, $(b,d)=(f,d)$. These two charts cover the vanishing locus. Thus
\[
 I_{B/C}=\operatorname{im}\big(\ell\otimes\bar F_1^{-1}|_C\longrightarrow\mathcal O_C\big),
       \qquad I_{B/X}=(b,d).
\]
Here $\deg\ell=-1$, as computed in Section~\ref{par:degree}. Hence $B$ is one point. Interchanging the particles replaces $(b,d)$ by $(a,c)$. The unmarked line does not distinguish the two ideals. The two-particle calculation following
Proposition~\ref{prop:surface-finite-completion} locates this point
in the chosen theta frame.

\par\smallskip\noindent\textbf{Recovering the rows.}\enspace
Allow a simple pole along $C$ only in direction $\ell$. Locally, in a basis $e_1,e_2$ adapted to $\ell$, this gives the bundle generated by $e_1/f,e_2$. If this bundle is isomorphic to $V$, the inclusion of $\bar E$ into it recovers $\mathbf W$ up to a common scalar. Indeed $V$ is simple. On $A$, projection to the chosen first summand of $\pi^*V$ gives the row $(a,b)$. Its kernel is the moving oper line. Only its restriction to $C$, where the row survives, coincides with the pullback of $\ell$.

Let $\mathcal K$ be the nontrivial line of order two in $\pi_*\mathcal O_A$. The action of this algebra on $V$ gives $J:V\to V\otimes\mathcal K^{-1}$ with $J^2=1$. On a split neighborhood take $J=\operatorname{diag}(1,-1)$. Write $\Delta=\det\mathbf W$ with local expression $f$. The map
\[
  H=\mathbf W^{-1}J\mathbf W,\qquad
  \varphi=\Delta H
  =\begin{pmatrix}ad+bc&2bd\\-2ac&-ad-bc\end{pmatrix}
\]
is globally defined after recording the twists. The first field takes values in $\mathcal K^{-1}$ with at most simple poles. The second is holomorphic with values in $L\otimes\mathcal K^{-1}$. Direct multiplication gives
\[
 \varphi^2=\Delta^2\mathrm{id},\qquad
 \det(T-\varphi)=T^2-\Delta^2,\qquad
 \operatorname{im}(\varphi|_C)\subset\ell\subset\ker(\varphi|_C),
\]
where inclusions suppress the indicated line twists. On the complement of the divisor the negative eigenline of $H$ on the chosen sheet is $\ker(a,b)$. Changing the sheet changes this line to $\ker(c,d)$.

\par\smallskip\noindent\textbf{What can be read off from the pole.}\enspace
On $C$ write the matrix as a column $(u,v)^{\mathsf t}$ times a row $(r,s)$. Then
\[
  \varphi|_C=2uv\binom{s}{-r}(r\ \ s).
\]
Where $uv\ne0$ its image gives the parabolic line. At the exceptional points one must saturate the image. In particular, zeros of the polar coefficient and zeros of the retained column are different conditions. The former depend on the two rows. The latter depend on the chosen particle.

In fact the polar coefficient vanishes in length two on $C$. Write $i_*G=\operatorname{coker}\mathbf W$. On $\widetilde C=\pi^{-1}C$ the quotient $\pi^*V\to\pi^*G$ has two components, each a section of a line of degree
\[
 2\deg G-c_1(\mathcal M_A)\cdot\pi^*C=2\cdot3-4=2.
\]
Neither component vanishes identically, since the cover of the smooth ample curve is connected and the deck involution interchanges them. Their zeros are disjoint by surjectivity. Locally the quotient is proportional to $(-v,u)$, so the displayed factorization gives length four upstairs and two downstairs.

\subsubsection{The theta bundle in arbitrary rank}
The decomposition $\pi^*V=\bigoplus_{j=0}^{N-1}(\sigma^j)^*\mathcal M_A$
explains the rigidity used in the example. Since $L^2=2N$, a smooth
member of $|L|$ has genus $N+1$.
The translates upstairs are pairwise nonisomorphic, since a principal polarization has trivial translation kernel. Their off-diagonal homomorphisms vanish, and a diagonal endomorphism invariant under the cyclic permutation is scalar. Therefore $\operatorname{End}_X(V)=\mathbb C$.

In fact $V$ is slope stable for any polarization. A rank-$k$ subsheaf pulls back to a subsheaf of the sum above. A nonzero maximal minor bounds its determinant degree by $k$ times the common slope. In case of equality every nonzero such minor is an isomorphism of determinant lines after double duals. Fix one invertible minor. Replacing a single index gives a different determinant line, so all these replacement minors vanish. The generic plane is a coordinate plane. No nonempty proper subset of the summands is invariant under the deck action.

\subsubsection{The parabolic reconstruction theorem}\label{par:degree}
Take a smooth $C\in|L|$, a rank-$N$ bundle $\bar E$ of trivial determinant and Euler characteristic zero, and a line subbundle $\ell\subset\bar E|_C$. The associated periodic filtration is
\[
 \bar E\supset \bar E_{\ell}:=\ker(\bar E\to i_*(\bar E|_C/\ell))\supset\bar E(-C),
 \qquad i:C\hookrightarrow X .
\]
Its upper modification is $V_{\ell}=\bar E_{\ell}(C)\subset\bar E(C)$. Impose the condition
\begin{equation}\label{par:sector}
                         V_{\ell}\simeq V .
\end{equation}
One may equivalently require $V_{\ell}$ to be slope semistable with
$H^0(A,\pi^*V_{\ell}\otimes\mathcal M_A^{-1})\ne0$. Indeed étale adjunction gives a nonzero map $V\to V_{\ell}$. Stability of $V$ forces full rank, and the common determinant makes it invertible. The determinant agrees since the modification has length one at the generic point of $C$.

\begin{theorem}\label{par:recon}
For fixed theta data, the inclusion $\bar E\hookrightarrow V_{\ell}$ recovers a morphism, unique up to a common nonzero scalar, $\mathbf W:\bar E\to V$. Its determinant divisor is $C$ and its kernel on $C$ equals $\ell$. Conversely every such map with smooth determinant divisor gives precisely this modification. On the distinct split chart this is the DELL Wronskian up to column scales.
\end{theorem}
\begin{proof}
Choose a basis $e_1,\ldots,e_N$ lifting a basis on $C$ with $\ell=\langle e_1\rangle$ there. If $f$ cuts out $C$, the modified bundle has basis $e_1/f,e_2,\ldots,e_N$. The inclusion is $\operatorname{diag}(f,1,\ldots,1)$. An identification in \eqref{par:sector} is unique up to a scalar by simplicity. Conversely a smooth determinant forces corank one everywhere on $C$, since all first derivatives of the determinant vanish at a point of higher corank. A unit minor reduces the matrix to this same local form. These identifications agree inside $\bar E(C)$. In the split case every column is nonzero. By adjunction
\[
 \operatorname{Hom}_X(\bar F_a,V)
 \simeq H^0(A,\mathcal M_A\otimes\pi^*\bar F_a^{-1})
\]
has dimension one, since the line on the right is a flat twist of a
principal theta line. These are precisely the columns of the orbit matrix.
\end{proof}

\par\smallskip\noindent\textbf{The numerical constraint.}\enspace
The quotient is $i_*G$, with $G=\ell\otimes\mathcal O_C(C)$. We have
\[
  \chi(G)=\chi(V)-\chi(\bar E)=1,\qquad
  \deg G=N+1,\qquad \deg\ell=1-N .
\]
Thus the line specifies the direction of the modification along an entire curve. Free flags in the fibers of the spectral line $G$ would supply no such information.

\par\smallskip\noindent\textbf{Dual convention.}\enspace
Equivalently $\bar E^\vee(-C)\subset V^\vee\subset\bar E^\vee$. The image of $V^\vee$ on $C$ is the hyperplane $\ell^\perp\subset\bar E^\vee|_C$. The retained point in rank two, and more generally the scheme of Theorem~\ref{par:minor}, is where the distinguished dual line lies in this hyperplane.

\subsubsection{The flat flag and a linear reconstruction test}
There is a parabolic way to supply the particle ordering. Choose a fixed smooth ample curve $D$ on $X$. Give $\bar E|_D$ a complete subbundle flag with degree-zero graded lines. This auxiliary flag is independent of $\ell$. In particular the negative-degree line on $C$ is not a step of the degree-zero flag. We impose no weights or invariance of the auxiliary flag under a Higgs field.

\begin{theorem}\label{par:flat}
With $\chi(\bar E)=0$ and $\det\bar E=\mathcal O_X$, the flag on $D$ extends uniquely to a filtration on $X$ by subbundles with flat line quotients. For pairwise distinct quotients the bundle splits and the flag orders its summands.
\end{theorem}
\begin{proof}
The restriction is semistable of degree zero. Any saturated subsheaf restricts injectively since its quotient is torsion-free. Thus $\bar E$ is slope semistable for $D$. Its stable factors have slope zero. A stable factor of rank greater than one has $H^0=H^2=0$ after every flat twist by stability and Serre duality. Its Euler characteristic is strictly negative, since equality would give zero Fourier-Mukai transform, contradicting inversion. A rank-one factor $I_T R$ has Euler characteristic $c_1(R)^2/2-\operatorname{length} T\le0$ by the Hodge index theorem, with equality only for a flat line. Additivity forces all factors to be flat lines. Extensions of locally free sheaves are locally free.

In any such filtration let the first prescribed line on $D$ land in the smallest possible step. Its projection to that graded line restricts to an isomorphism by degree zero. The resulting map from the graded line into the step on $D$ lifts uniquely on $X$. Indeed the obstruction and ambiguity are $H^1,H^0$ of a flat-filtered bundle twisted by $-D$, both zero by duality and Kodaira vanishing. The lift splits the projection. Repeat in the quotient. The vanishing also gives uniqueness there. Distinct flat lines have no extensions between them, proving the last assertion.
\end{proof}

\par\smallskip\noindent\textbf{Computing the initial row.}\enspace
On a split chart where the canonical columns have generically full rank, restrict the $N$-dimensional space
\[
 H^0(A,\pi^*\bar E^\vee\otimes\mathcal M_A)\ \longrightarrow\
 H^0(\pi^{-1}C,(\pi^*\ell)^\vee\otimes\mathcal M_A).
\]
Its kernel is $\operatorname{Hom}_X(V_{\ell},V)$, since vanishing on $\ell$ is exactly the condition to extend over $e_1/f$. In the theta sector it is one-dimensional. Conversely a kernel vector with every component nonzero has generically invertible orbit matrix. Its extension is an isomorphism by equality of determinants. This tests \eqref{par:sector} using linear equations.

\subsubsection{Cyclic Higgs fields and the oper flag}
Fix the primitive character line $\mathcal K$ and trivialization of $\mathcal K^N$ for which $\pi_*\mathcal O_A=\bigoplus_{j=0}^{N-1}\mathcal K^j$ as a cyclic algebra. Multiplication on $V$ defines the isomorphism $J:V\to V\otimes\mathcal K^{-1}$. In a sheet frame its eigenvalues are $1,\zeta,\ldots,\zeta^{N-1}$ with $\zeta$ a primitive $N$th root in the chosen order. Set
\[
 H=\mathbf W^{-1}J\mathbf W,\qquad
 \varphi_j=\Delta H^j=\operatorname{adj}(\mathbf W)J^j\mathbf W,\qquad
 \varphi=\varphi_1,\qquad \Delta=\det\mathbf W .
\]
Each $\varphi_j$ belongs to $H^0(X,\operatorname{End}(\bar E)\otimes L\otimes\mathcal K^{-j})$. We use $\operatorname{End}$ also for the endomorphism bundle. These are line-valued fields on a surface. They are not $\Omega^1_X$-valued Higgs forms. Their identities include
\[
 \varphi_i\varphi_j=\Delta\varphi_{i+j},\quad
 \varphi_1\varphi_{-1}=\Delta^2\mathrm{id},\quad
 \det(T-\varphi)=T^N-\Delta^N.
\]
In particular both directions have at most simple poles before clearing the denominator. Modulo $C$, each cleared field has image in $\ell$ and kills $\ell$. Indeed the adjugate has image $\ell$ there and $\mathbf W$ kills $\ell$. The two directions here come from the finite cover. The analogy is with the paired maps of the Ruijsenaars description \cite{Pen} and does not assert a degeneration theorem for the fields.

\par\smallskip\noindent\textbf{The cyclic flag.}\enspace
Put $E=\pi^*\bar E$ and let $\Phi:E\to\sigma^*E$ be its canonical descent lift. Let $s^{(j)}$ be projection of $\pi^*\mathbf W$ to $(\sigma^j)^*\mathcal M_A$. Then $s^{(j)}=(\sigma^j)^*s^{(0)}\Phi^{[j]}$. On the split chart where $\mathbf W$ is invertible the two flags are
\[
 \mathcal L_{N-k}=\bigcap_{j=0}^{k-1}\ker s^{(j)}
             =\bigoplus_{j=k}^{N-1}\ker(H-\zeta^j),\qquad
 F_i^{\rm M}=\pi^*\Big(\bigoplus_{a=N-i+1}^N\bar F_a\Big).
\]
We trivialize $\pi^*\mathcal K$ in the sheet convention and suppress pullbacks of fields. Omitting row zero and shifting the remaining rows gives
$\Phi(\mathcal L_i)\subset\sigma^*\mathcal L_{i+1}$. The extra equation supplied by the next row cuts the kernel on $\mathcal L_i$ down to $\mathcal L_{i-1}$. This proves the oper isomorphism on successive one-dimensional quotients. The Miura flag is horizontal.

On a smooth determinant curve the pullback curve is connected by ampleness. No proper consecutive row wedge vanishes identically there. Translating such vanishing would kill every consecutive $(N-1)$-fold wedge, contradicting generic corank one. The row flags extend in codimension one. The closure of their joint graph with the translates carries the limiting flags at base points.

\subsubsection{What the Higgs field remembers}
The characteristic polynomial determines $[\Delta]\in |L|$. Its spectral surface has a simple normalization. In the total space of $L\otimes\mathcal K^{-1}$ consider $T^N=\Delta^N$. Off $C$ the coordinate $T/\Delta$ describes the cyclic cover $A$. At a point of smooth $C$ its $N$ local branches meet. The normalization of this spectral surface is $A$. The moving DELL curve is its collision divisor downstairs.

\par\smallskip\noindent\textbf{Two orders.}\enspace
The spectral algebra and an intermediate algebra in the normalization are
\[
 \mathcal B=\bigoplus_{j=0}^{N-1}\mathcal K^j(-jC)
 \ \subset\ \mathcal B'=\mathcal O_X+I_C\,\pi_*\mathcal O_A
 \ \subset\ \pi_*\mathcal O_A .
\]
The first formula follows by sending $T$ to $f$ times the local character generator. The intermediate algebra acts on $\bar E$ because $V(-C)\subset\bar E\subset V$. It agrees with $\mathcal B$ for $N=2$ and is larger for $N>2$.

Over a split discrete valuation ring $R$ transverse to $C$, write $V=R^N$. The lattice $\bar E$ consists of $v$ satisfying $\sum_j\alpha_jv_j=0\bmod f$. At the generic point every $\alpha_j$ is nonzero modulo $f$, by deck symmetry of the quotient on the integral pullback curve. The maximal ideal of $\mathcal B'$ is $fR^N$. Its product with $\bar E$ is $fR^N$, since each coordinate projection of the lattice is onto. Thus $\bar E$ requires $N-1$ generators there. For $N>2$ a spectral line bundle on the singular surface would miss this module.

\par\smallskip\noindent\textbf{Recovering the modification without being given the line.}\enspace
For the constructed family one has an intrinsic saturation formula
\begin{equation}\label{par:hull}
 V=\left(\sum_{j=0}^{N-1}H^j(\bar E\otimes\mathcal K^j)\right)^{**}\subset\bar E(C).
\end{equation}
The shifts generate the normalization algebra acting on the lattice. In codimension one each projection is onto, as just seen. Taking double duals recovers $V$. The line on $C$ is the saturation of the sum of the images of the cleared fields. At the generic point the generating character does not preserve the hyperplane with all $\alpha_j\ne0$, so already $\varphi$ has rank one there.

Conversely, start with a $\mathcal K^{-1}$-valued meromorphic endomorphism
$H$ of $\bar E$ satisfying $H^N=1$. Assume all its powers are regular off
a smooth $C\in |L|$ and have at most simple poles there. If the pooled polar image has generic rank one, the hull in \eqref{par:hull} is a vector bundle on the smooth surface with quotient of generic length one along $C$. Its inclusion has determinant divisor $C$, hence is an elementary modification everywhere. The hull is a module over $\pi_*\mathcal O_A$, locally free of rank one upstairs by the cyclic field extension and étale splitting. Require that line to be $\mathcal M_A$ for the chosen sheet. This recovers the same theta sector and the flag.

If $\ell$ is given, the extension condition is particularly simple. Require $H(V_{\ell})\subset V_{\ell}\otimes\mathcal K^{-1}$. Then $\operatorname{Hom}(V_{\ell},V_{\ell}\otimes\mathcal K^{-1})$ is one-dimensional by $J$ and simplicity. With $H^N=1$ only a root of unity remains, fixed by the sheet convention.

\subsubsection{The retained ideal, including singular supports}
Let $\bar E\twoheadrightarrow\bar F_1$ be the flat quotient with kernel $\bar E'$, given by the last step of the ordered flag. The following statement does not require a splitting. Assume only that $\mathbf W:\bar E\to V$ has integral determinant curve $C\in |L|$, that $\det\bar E=\mathcal O_X$ and that $\chi(\bar E)=0$. Keep $\bar F_1$ flat. Let $B$ be the scheme of maximal minors of $\mathbf W'=\mathbf W|_{\bar E'}$.

\begin{theorem}\label{par:minor}
With $i_*G=\operatorname{coker}\mathbf W$ and $\ell=\ker(\mathbf W|_C)$, one has
\[
 \ell=G(-C),\qquad
 I_{B/C}=\operatorname{im}\big(\ell\otimes\bar F_1^{-1}|_C\longrightarrow\mathcal O_C\big),
 \qquad \operatorname{length} B=N-1 .
\]
The sheaves $G$ and $\ell$ are torsion-free of rank one on $C$. On $X$,
\[
 \begin{aligned}
 I_{B/X}&=\operatorname{Fitt}_0\!\left(\operatorname{coker}[V^\vee\to(\bar E')^\vee]\right),\\
 \operatorname{coker}\mathbf W'&= I_{B/X}\otimes L\otimes\bar F_1,\qquad
 G=I_{B/C}\otimes\bar F_1|_C\otimes\omega_C .
 \end{aligned}
\]
\end{theorem}
\begin{proof}
The length-one locally free resolution gives purity and generic rank one on the integral curve. Restriction to $C$ gives the kernel by the first Tor sheaf. In a local ring write $f=\det\mathbf W$. If $\mathbf W v=f w$, multiplication by the adjugate gives $v=\operatorname{adj}(\mathbf W)w$. Thus the image of the adjugate modulo $f$ is the whole kernel, including where the corank jumps. Its projection to the distinguished quotient is the row of signed retained minors. These minors already generate an ideal containing $f$ by expansion along the missing column.

If that projection vanished identically, the composite of the quotient with $\mathbf W^{-1}$ would extend across $C$ by divisibility of its numerator by $f$. This gives a nonzero map $V\to\bar F_1$, impossible by adjunction and anti-ampleness upstairs. Thus $\ell\to\bar F_1|_C$ is injective with finite cokernel. Its length is
\[
 \chi(\mathcal O_C)-\chi(G(-C))=-N-(1-2N)=N-1.
\]
The Fitting identity is the definition by minors. Wedging with the retained columns gives the formula for $\operatorname{coker}\mathbf W'$ off the finite locus, with image the indicated ideal everywhere. The kernel is precisely $\bar E'$ by extension of the coefficients across codimension two. Finally $\omega_C=\mathcal O_C(C)$ by adjunction.
\end{proof}

This is a scheme-theoretic statement. At a singular support a coherent parabolic subsheaf can replace the line. A pointwise choice in the larger kernel would lose the ideal.

The upper modification still makes sense here. In the local frame, identify $V$ with $\mathbf W^{-1}\mathcal O_X^N$ inside $f^{-1}\mathcal O_X^N$. A vector $v/f$ belongs to this lattice if and only if $\mathbf W v\equiv0\bmod f$, which is exactly the condition that $v\bmod f$ lies in $\ell$. Thus the coherent kernel determines the full lattice. For instance $\left(\begin{smallmatrix}v&u^2\\ u&v\end{smallmatrix}\right)$ on the cusp $v^2=u^3$ gives the projected ideal $(v,u^2)$, even though the numerical matrix at the origin is zero. This last example is local and has no global degree constraint.

\subsubsection{Restriction to a genuine curve Hitchin problem}\label{par:auxcurve}
Choose a fixed smooth $D\in|L\otimes\mathcal K^{-1}|$ and restrict to smooth $C$ transverse to $D$. A smooth member of $|L|$ gives a smooth member of this translated system by the polarization isogeny. Adjunction identifies $(L\otimes\mathcal K^{-1})|_D=\omega_D$, after fixing the invariant two-form. Thus
\[
 \varphi_D\in H^0(D,\operatorname{End}(\bar E_D)\otimes\omega_D),\quad
 \det(T-\varphi_D)=T^N-(\Delta|_D)^N,\quad
 R=C\cap D,\qquad \operatorname{length} R=2N .
\]
At each point of $R$ the value lowers the filtration $\bar E_x\supset\ell_x\supset0$. The field $\varphi_D$ is holomorphic, so its logarithmic residue is zero. The meromorphic field $H_D$ has the character twist. Here the points move with the level. This is a constrained family inside a curve problem, with a different role for the marks from the fixed parabolic points of \cite{SWW}.

\par\smallskip\noindent\textbf{Reconstruction from the curve.}\enspace
Use the distinct split locus. Require the ordered flat lines on $D$ to be restrictions from $X$ and the upper modification at the marked lines to be $V|_D$. The last characteristic coefficient recovers $[\Delta|_D]$. It extends uniquely projectively to $[\Delta]$ because the restriction sequence for $L$ has kernel sheaf $\mathcal K$, acyclic. Restriction on flat lines is injective by the sequence for a flat line twisted by $-D$. The bundle $V|_D$ is simple since $\pi^*\operatorname{End}(V)$ splits into flat lines and $H^0,H^1$ of their twists by $-\pi^*D$ vanish.

The modification gives $\mathbf W_D$ up to scalar. Every column extends uniquely because
\[
 H^i(X,V\otimes\bar F_a^{-1}(-D))=0,\quad i=0,1.
\]
Indeed upstairs the associated line has class $(1-N)c_1(\mathcal M_A)$. The extended determinant restricts to the prescribed section up to scalar, so it gives $C$. Recompute $\varphi_D$ by conjugation as a compatibility test if it was supplied independently. Thus the curve data recover the surface map and the retained scheme even if $B$ misses $D$.

\par\smallskip\noindent\textbf{Why the symplectic form must come from the surface.}\enspace
The ordinary Hitchin Liouville form on this split family pairs the diagonal entries of $\varphi_D$ with variations in $H^1(X,\mathcal O_X)$ restricted to $D$. Each entry extends to a section of $\mathcal O_X(D)$. Its boundary in $H^1(X,\mathcal O_X)$ under adjunction is zero. That boundary is dual to restriction by Serre duality, so every pairing vanishes. The ordinary cotangent two-form therefore pulls back to zero. Curve reconstruction is faithful here, but endowing the locus with the DELL form requires the surface construction.

\par\smallskip\noindent\textbf{The auxiliary spectral curve.}\enspace
The restriction $\mathcal K|_D$ has order $N$ by injectivity on flat lines. The normalization of $T^N=(\Delta|_D)^N$ is the connected étale cover $\pi^{-1}D$, of genus $N^2+1$. The $2N$ ordinary $N$-fold points have delta invariant $N(N-1)/2$ each. The resulting arithmetic genus is $N^3+1$, as expected for the canonical degree-$N$ spectral construction over a genus-$(N+1)$ curve. For $N=2$ this gives a genus-five normalization with four nodes. This singular curve is distinct from the moving smooth support on $X$.

\subsection{The Poisson structure and spectral reduction}\label{sec:dell-quot}
We first forget the ordering. This gives a smooth space even when
the characters meet. The form will be normalized on the separated
chart of Theorem~\ref{thm:dell-retained-darboux}. The computation of
its extension uses the universal line and also applies when one
of the two periods degenerates.
\subsubsection{From the quotient to a Hilbert scheme}
Put $S=\operatorname{Pic}^0(X)$, with $\mathcal P_\delta=\bar F_\delta^\vee$ the flat line at $\delta\in S$. The Poincaré transform of a finite-length sheaf $T$ on $S$ is denoted $\mathsf F(T)$. It is a flat-filtered vector bundle. We need only the finite-length part of Fourier-Mukai theory \cite{RepMu}.

\begin{theorem}\label{par:Hilb}
The uncentered quotient locus of \eqref{par:quot} is an open chart of $S^{[N]}$ cut out by the support and regularity conditions. Fixing the center gives the corresponding open of $\Sigma^{-1}(0)$, where $\Sigma$ adds the points with multiplicities. This description works on the two glued surfaces below with $S$ their smooth degree-zero Picard group. It includes nonreduced particle schemes whenever the quotient conditions hold.
\end{theorem}
\begin{proof}
Here are the three inputs, verified at the two boundaries in Sections~\ref{par:hom3} and~\ref{par:hom2}. Flat lines other than $\mathcal O_X$ are acyclic. The cup algebra of $H^*(\mathcal O_X)$ is exterior on its two-dimensional $H^1$. Finally
\[
    h^0(V\otimes\mathcal P_\delta)=1,\qquad H^{>0}(V\otimes\mathcal P_\delta)=0.
\]
On the smooth surface the last assertion follows by pulling the flat line to the principal cover and applying the projection formula.

The functor $\mathsf F$ induces isomorphisms on Ext between finite-length sheaves. For two distinct points both sides vanish. At one point the degree-one map is the Kodaira-Spencer isomorphism $T_\delta S\simeq H^1(\mathcal O_X)$ of the universal line. The exterior algebra calculation and the Koszul resolution give all degrees. Induct by exact sequences. Every flat-filtered bundle arises this way by extension, so write $\bar E^\vee=\mathsf F(T)$.

Let $\mathcal U$ be the line on $S$ with fiber $H^0(V\otimes\mathcal P_\delta)$. By base change the map $V^\vee\to\mathsf F(T)$ is a section of $\mathcal U\otimes T$, equivalently a homomorphism $\mathcal U^{-1}\to T$. It is onto, since otherwise the original map factors through rank less than $N$. Thus $T=\mathcal U^{-1}|_Z$ for a unique length-$N$ scheme $Z$. The converse takes the universal restriction and transforms it. Generically invertible evaluation, integral support and the stated local freeness on the support are open conditions. The determinant of $\bar E^\vee$ is $\mathcal P_{\Sigma Z}$ by a point filtration. This proves the pointwise assertion. We verify the local moduli statement next.
\end{proof}

\subsubsection{The quotient chart and the Poisson bracket}
The universal evaluation of Theorem~\ref{par:Hilb} gives a morphism to the Quot space. The matrix is injective as a sheaf map on each admissible fiber, hence its cokernel is flat over the parameter space. We check that the morphism is an open immersion on this locus.

\par\smallskip\noindent\textbf{Infinitesimal verification.}\enspace
The tangent space to Quot at \eqref{par:quot} is $\operatorname{Hom}(\bar E,i_*G)$. The long exact sequence and the Ext calculation of Theorem~\ref{par:Hilb} give
\[
 \dim\operatorname{Hom}(\bar E,i_*G)
 = \dim\operatorname{Hom}(\bar E,V)-\dim\operatorname{End}(\bar E)+\dim\operatorname{Ext}^1(\bar E,\bar E)
 = N-N+2N=2N .
\]
In fact $\operatorname{End}(T)=H^0(\mathcal O_Z)$ and $\dim\operatorname{Ext}^1(T,T)=2N$ by Serre duality and zero Euler pairing for finite-length sheaves on a smooth surface. Also $\operatorname{Ext}^1(\bar E,V)=0$ by the flat filtration.

A tangent vector with constant quotient yields a trivial first-order deformation of $\bar E^\vee$ with its map from $V^\vee$. By the Ext isomorphism the corresponding deformation of $T$ is trivial. Under a trivialization, any movement of the generating section differs by an endomorphism of $T$, since it generates the cyclic module. The annihilator ideal is therefore unchanged. This proves injectivity on tangent spaces. The source is smooth of dimension $2N$ by the Hilbert theorem for a smooth surface \cite{Fog}. Equivalently, on completed local rings we have a surjection to a power series ring of dimension $2N$ from a ring of embedding dimension $2N$, hence an isomorphism. The map is étale and injective on geometric points, as required.

\begin{theorem}\label{par:poisson}
The uncentered quotient locus has a regular Poisson bracket with the
two determinant parameters as local Casimirs. On the centered locus
with distinct particles, in local ordered coordinates,
\[
 \Omega=\sum_a dq_a\wedge d\log P_a,\qquad
 \{q_a,\log P_b\}=\delta_{ab}-1/N .
\]
The brackets within each set of coordinates vanish. The induced bracket on the unmarked Hilbert chart extends through nonreduced schemes. On the open where flats are distinct one may order them or distinguish one by finite étale pullback.
\end{theorem}
Here the two parameters are the coordinates of the single flat line $\det\bar E$ on the surface Picard group. The proof and the origin of the normalization follow.

\begin{proof}
Write $\mathcal Q=i_*Q=\operatorname{coker}\mathbf W^\vee$. This perfect sheaf has a resolution
\[
             0\longrightarrow V^\vee\longrightarrow\bar E^\vee
                        \longrightarrow\mathcal Q\longrightarrow0 .
\]
For deformations $u,v$ take the Yoneda product and trace in $H^2(\mathcal O_X)$. On the smooth surface this is the Mukai pairing \cite{Muk}. On the glued surface the same trace is defined for perfect complexes and the dualizing line is trivial by the opposite logarithmic residues at the two sections. We compute on our family directly.

\par\smallskip\noindent\textbf{Trace additivity.}\enspace
For an exact sequence of flat families of perfect sheaves, push out by multiplication by $s$ on the subobject. For $s\ne0$ the middle family is isomorphic to the original one. At $s=0$ it splits. The trace of the product of two Kodaira-Spencer classes in the original base directions is regular in $s$, by the relative evaluation trace for a perfect complex. It is consequently the sum of the two diagonal traces. Applying this to the resolution, the fixed $V^\vee$ contributes zero. At split points the entire pairing is the sum of cup products on the $N$ flat lines of $\bar E^\vee$.

The cup on $H^1(\mathcal O_X)$ is nondegenerate alternating in dimension two. We choose the scalar trace so the form on a single character is $dq\wedge d\log P$. In $\delta=(-Nq,\nu)$ this is $(-2\pi i/N)\,d\delta_1\wedge d\delta_2$. The same normalization on the two boundary charts is recorded in Section~\ref{par:family}. On the whole quotient chart the pairing equals the Hilbert-scheme extension of the sum of these forms, by density and regularity. The Hilbert form is symplectic \cite{BeauvilleHilbert}. This proves closedness and nondegeneracy before fixing the center.

\par\smallskip\noindent\textbf{Removing the center.}\enspace
Let $T$ take a tangent vector of the group $S$ to simultaneous translation of all points. On the Hilbert scheme $d\Sigma\circ T=N\mathrm{id}$ in invariant tangent coordinates. The projector
\[
              \Pi=\mathrm{id}-\tfrac1N T\,d\Sigma
\]
projects orthogonally to $\ker d\Sigma$ for the symplectic form, as one checks on distinct points. Apply $\Pi$ to both legs of the full Poisson tensor. Locally take an $N$th root of the sum and translate by its negative. This splits off the translation factor, so the projected tensor satisfies Jacobi. Different choices differ by symplectic translations. This proves Theorem~\ref{par:poisson}. No assertion of a constant global number of $N$th roots in a degenerating family is needed.

\end{proof}
\subsubsection{Spectral reduction and separated coordinates}
Return to the centered locus. On the regular chart take $C$ integral
and Cartier, smooth except for ordinary nodes where it meets the double
curve of a glued surface transversely. Require $Q$ invertible on $C$.
Dualizing \eqref{par:quot} gives
$Q=G^\vee\otimes\omega_C=\ell^\vee$ by adjunction. In particular
$\deg Q=N-1$. Use $\omega_X=\mathcal O_X$, $H^{>0}(L)=0$, $h^0(L)=N$ as verified below. The sequence of local and global deformations of the spectral line is
\[
  0\to H^1(\mathcal O_C)\to\operatorname{Ext}^1_X(i_*Q,i_*Q)
          \to H^0(\omega_C)\to0.
\]
Indeed the sheaf Ext in degree one is the normal line by a local Cartier resolution. The vertical subspace is isotropic since its products factor through $H^2(\mathcal O_C)=0$. The cross pairing is Serre duality by adjunction. These statements also follow by composing the local two-term resolutions with the transition cocycles of $Q$.

\par\smallskip\noindent\textbf{The reduced spectral space.}\enspace
Deformations in $|L|$ form the subspace $H^0(L)/\langle\Delta\rangle$ of $H^0(\omega_C)$. Its annihilator is the image of $H^1(\mathcal O_X)$ in $H^1(\mathcal O_C)$ by the dual restriction sequence. Thus the null directions on the fixed-linear-system family are precisely tensor products with restrictions of flat lines from $X$. Locally the reduced fiber is
\begin{equation}\label{par:red}
          \operatorname{Pic}^{N-1}(C)\big/\operatorname{im}\big(\operatorname{Pic}^0(X)\to\operatorname{Pic}^0(C)\big).
\end{equation}
Both base and reduced fiber have dimension $N-1$. On the centered parabolic chart the trace form is nondegenerate by Theorem~\ref{par:poisson}. The map to the reduction therefore has invertible differential by dimension. The centered chart can be a finite cover. The support functions commute because their fibers are Lagrangian.

\par\smallskip\noindent\textbf{The parabolic Abel map.}\enspace
Let $B$ be the retained scheme, disjoint from the singularities. Projection of $\ell$ to $\bar F_1$ gives $Q=\ell^\vee=\mathcal O_C(B)\otimes\bar F_1^{-1}|_C$. Thus its reduced class is represented by $\mathcal O_C(B)$. For reduced $B$ the form pulled back along this representative is
the sum of the contributions of its points. Indeed apply trace additivity to $\mathcal O_C\subset\mathcal O_C(B)$. The trace contribution of $\mathcal O_C$ vanishes by the fixed bundles in $\mathcal O_X(-C)\to\mathcal O_X$. At a smooth point the Koszul resolution of its skyscraper gives the local surface pairing. With the normalization of the particle form this is
\begin{equation}\label{par:sep}
               \Omega=-\sum_{b\in B} dz_b\wedge d\log\lambda_b .
\end{equation}
At a multiple point the sum means the regular extension on the Hilbert
scheme of the smooth surface locus. The scale on smooth fibers is fixed by the retained two-form calculation in Theorem~\ref{thm:dell-retained-darboux}. Continuation to either edge is justified in Section~\ref{par:family}.

\subsubsection{Interpolation and the marked collision}
For the distinguished flat quotient write $\bar E'=\ker(\bar E\to\bar F_1)$. Locally a representative $v$ of $\ell$ satisfies $\mathbf W v=f w$ with $f=\det\mathbf W$. Multiplication by $\operatorname{adj}\mathbf W$ gives $v=(\operatorname{adj}\mathbf W)w$. Projection to the quotient therefore gives the row of signed maximal minors of $\mathbf W|_{\bar E'}$. In particular
\[
 I_{B/C}=\operatorname{im}(\ell\otimes\bar F_1^{-1}|_C\to\mathcal O_C).
\]
On an integral support the projection is generically nonzero. Otherwise the quotient composed with $\mathbf W^{-1}$ extends to a map $V\to\bar F_1$, which vanishes by duality and the cohomology used in Theorem~\ref{par:Hilb}. Since $\chi(\mathcal O_C)=-N$ and $\chi(\ell)=1-2N$, the length is $N-1$.

\par\smallskip\noindent\textbf{The exact interpolation condition.}\enspace
Assume $B$ lies in the smooth part of the surface. Wedging the retained columns gives
\[
  0\to\bar E'\otimes\bar F_1^{-1}\to V\otimes\bar F_1^{-1}
                \to I_B L\to0 .
\]
This follows by maximal minors at $B$ and by splitting the retained injection elsewhere. On distinct flat factors the left side is acyclic. Hence $h^0(I_BL)=1$ and $H^1(I_BL)=0$, on the smooth surface and on both glued limits. Even when factors coincide the exact sequence gives
\[
 h^0(I_B L)=1+\dim\operatorname{Hom}(\bar E',\bar F_1)
\]
by duality, using $H^2(I_BL)=0$ and $\chi(I_BL)=1$. Thus the full interpolation statement is independent of a small-coupling expansion.

\par\smallskip\noindent\textbf{Why the ordered resolution needs care.}\enspace
At a simple collision involving the distinguished particle take local relative coordinates $u,v$ and hold the other directions fixed. The relative form is $c\,du\wedge dv$ for $c\ne0$. The nested Hilbert chart resolving the collision writes $v=u w$, recording the tangent line $[1:w]$. The unmarked Hilbert chart has coordinates $r=u^2,w$ by exchange of the two points. The two forms are
\[
              c u\,du\wedge dw,\qquad (c/2)\,dr\wedge dw .
\]
Consequently the inverse on the marked resolution has a simple pole. No regular bivector there agrees with the regular-chart bracket, since $d(u^2)$ vanishes at $u=0$ while $\{r,w\}$ downstairs is a nonzero constant. At $N=2$ this is the centered Kummer chart. In higher rank it is the same transverse calculation. Keeping the unmarked quotient as phase space avoids this obstruction.

\subsubsection{A scheme-theoretic inverse from the spectral line}
There is a useful direct inverse that also works with the two nodal limits. Denote by $p_S:X\times S\to S$ projection and by $\mathcal P$ the normalized universal line. For a sheaf on $X$, suppress pullback from $X$. Then
\begin{equation}\label{par:inverse}
 I_Z=\operatorname{Fitt}_1\!\left(R^1p_{S*}(\mathcal Q\otimes\mathcal P^{-1})\right).
\end{equation}
In particular we can recover the entire particle scheme from the spectral sheaf, without identifying the individual marked points beforehand.

\begin{proof}
The complex $\mathbf R p_{S*}\mathcal P^{-1}$ is supported at the origin by flat-line acyclicity. It is perfect, with fiber dimensions $1,2,1$ there. Locally choose a minimal free complex with these ranks. The linear term of its differential in a tangent direction is the connecting map for the corresponding first-order deformation of the trivial line, hence cup product by the Kodaira-Spencer class. The two entries of the last differential are independent parameters by the perfect alternating cup product. Their relations form a free module generated by the Koszul relation. The first differential is a unit times this generator since it too has nonzero linear part. Thus
\[
              \mathbf R p_{S*}\mathcal P^{-1}\simeq k_0[-2]
\]
up to a constant line. This argument uses only the cohomology inputs of Theorem~\ref{par:Hilb}. In the boundary case the complexes remain perfect by proper flat cohomology and base change for a line bundle.

Pull this calculation back by the difference map of $S\times S$. The ratio of the two universal lines has that difference as parameter. Tensor with the finite sheaf $T$ in the first variable and project to the second. The difference kernel is the diagonal in degree two, flat over either factor. Consequently
\[
       \mathbf R p_{S*}(\bar E^\vee\otimes\mathcal P^{-1})\simeq T[-2].
\]
For $V^\vee$ the analogous complex is $\mathcal U^\vee[-2]$ by Serre duality, up to the same harmless choices of constant lines. The spectral resolution now gives
\[
 0\longrightarrow R^1p_{S*}(\mathcal Q\otimes\mathcal P^{-1})
 \longrightarrow\mathcal U^\vee\longrightarrow T\longrightarrow0.
\]
Surjectivity uses that $\mathcal Q$ has one-dimensional support. The kernel is $I_Z\otimes\mathcal U^\vee$ since the annihilator of $T$ is $I_Z$. The first Fitting ideal of a finite-colength ideal on a smooth surface is the ideal itself by the Hilbert-Burch resolution. This proves \eqref{par:inverse}.
\end{proof}

At distinct points the same inverse finds the characters with $\operatorname{Hom}_C(\ell,\bar F|_C)\ne0$. Indeed $H^0$ and $H^1$ of $V^\vee\otimes\bar F$ vanish. Thus every such homomorphism comes from a flat quotient of $\bar E$.

\subsubsection{Particles, flags and Fourier-Mukai duality}
We now return to the smooth Abelian surfaces $X$ and $S=\widehat X$.
Use normalized Poincaré kernels for the derived transforms $\mathsf F_S$ from $S$ to $X$ and $\mathsf F_X$ in the other direction. Write $\mathcal P_\delta$ for the flat line on $X$ corresponding to $\delta\in S$ and likewise $\mathcal P_b$ on $S$ for $b\in X$. In this Fourier-Mukai description we absorb the fixed shift in
\eqref{eq:dell-surface-evaluation} into the choice of the type-$(1,N)$
line $M$ on $S$. This leaves $\phi_M$ unchanged. With this convention
\[
 \mathsf F_S(M)=V^\vee,\qquad
 \bar F_a^\vee=\mathcal P_{\delta_a},\qquad
 \delta_a=(-Nq_a,(2\pi i)^{-1}\log P_a),\qquad \sum_a\delta_a=0 .
\]
For clarity, put $\alpha=\phi_{\mathcal M_A}:A\to\widehat A$ and $\rho=\widehat\pi:S\to\widehat A$. Take $M=\rho^*\alpha_*\mathcal M_A$ up to a constant line. The isogeny formula gives $\mathsf F_S M=\pi_*\alpha^*\mathsf F_A\mathcal M_A$. The theorem of the square gives $\alpha^*\mathsf F_A\mathcal M_A\simeq\mathcal M_A^{-1}$ up to a constant, and $\pi$ is étale. This fixes the sign in the evaluation formula. We use the standard inversion and isogeny identities of \cite{RepMu}.

\par\smallskip\noindent\textbf{The evaluation matrix.}\enspace
For a length-$m$ scheme $Y\subset S$, $m\le N$, write
\[
 E_Y=\mathsf F_S(M|_Y)^\vee,\qquad
 W_Y:E_Y\longrightarrow V .
\]
Here $W_Y$ is dual to the transform of restriction $M\to M|_Y$. The target of restriction has a filtration by skyscraper sheaves. Hence $E_Y$ is a bundle filtered by flat lines, $\det E_Y=\mathcal P_{-\sum Y}$, where the sum counts multiplicities. For $m=N$ and distinct points these are the original columns by adjunction. At nonreduced schemes they record jets.

In the notation of Theorem~\ref{par:Hilb}, $\mathcal U^{-1}=M$ up to
a constant line. A last flat quotient of $\bar E$ gives a length-one
subsheaf of $M|_Z$, or equivalently
\[
 Z'\subset Z,\quad \operatorname{length} Z'=N-1,\quad
 \delta=-\sum Z',\qquad
 0\longrightarrow E_{Z'}\longrightarrow E_Z\longrightarrow
 \mathcal P_{-\delta}\longrightarrow0
\]
up to constant lines. A full flag gives a nested chain. At coincident particles different chains can occur even for fixed $Z$. For instance $\mathbb C[u,v]/(u,v)^2$ admits a projective line of length-two quotients, since one may kill any line in the span of $u,v$.

\par\smallskip\noindent\textbf{The successive quotients.}\enspace
Writing $Z_i$ for the subscheme of length $i$ in the chain, we get surjections
\[
 V\twoheadrightarrow V/E_{Z_1}\twoheadrightarrow\cdots
 \twoheadrightarrow V/E_{Z_{N-1}}\twoheadrightarrow i_*G .
\]
Each arrow kills a flat line. The penultimate quotient is the ideal in Theorem~\ref{par:minor} with its specified line twist. These quotients encode the ordering, while the orbit rows encode the oper flag.

\subsubsection{A global retained map in Picard rank one}
In this and the next two subsubsections assume $\operatorname{NS}(S)=\mathbb Z c_1(M)$, equivalently $\operatorname{NS}(X)=\mathbb Z c_1(L)$. In particular every member of $|L|$ is integral. The unmarked transform in this setting is familiar from the generalized Kummer system \cite{GulbrandsenKummer,HM}. We give the argument for the retained scheme, for which the length is one smaller.

\par\smallskip\noindent\textbf{A rank bound.}\enspace
Let $Y\subset S$ have length $1\le m\le N$. The image $U$ of $W_Y$
has rank $k>0$ by Fourier-Mukai inversion. If $k<N$, its degree for $L$ is nonnegative since $E_Y$ is semistable of slope zero. By stability of $V$,
\[
 0\le c_1(U)\cdot L < kL^2/N<L^2 .
\]
Thus $c_1(U)$ is numerically zero. A saturation has the same bound, so there is no divisorial defect. The kernel and image are semistable of slope zero. Their Euler characteristics sum to zero, so the stable-factor argument of Theorem~\ref{par:flat} makes both sheaves flat-filtered. If $k<m$, dualization would make the restriction transform factor through a flat-filtered bundle of rank $k$, hence the surjection $M\to M|_Y$ through a sheaf of length $k$. This is impossible. Consequently $k=m$. For $m<N$ a finite saturation defect is also impossible, since $\operatorname{Ext}^1_X(T,E_Y)=0$ for finite-length $T$ and the saturation is torsion-free. For $m=N$ the determinant is nonzero and the quotient is pure on its integral support.

\par\smallskip\noindent\textbf{The dual transform.}\enspace
Put $r=N-1$ and let $\mathsf G_S=\mathbf R\mathcal H om_X(\mathsf F_S(-),\mathcal O_X)$. Define $\mathsf G_X$ symmetrically. Duality and inversion yield $\mathsf G_X\mathsf G_S\simeq\mathrm{id}$. For $Z'\in S^{[r]}$ the two-term complex $[E_{Z'}\to V]$ in degrees $-1,0$ has only one cohomology sheaf,
\begin{equation}\label{par:rtrans}
 \mathsf G_S(M I_{Z'})=I_B L\otimes\mathcal P_{-\delta},\qquad \delta=-\sum Z'.
\end{equation}
Indeed the quotient is torsion-free of rank one with that determinant. Its Euler characteristic is one, so $\operatorname{length} B=N-1$. Its ideal is the retained-minor ideal by the wedge map. This also defines a morphism $\beta:S^{[r]}\to X^{[r]}$. In families the two bundles have a fiberwise injective sheaf map. Its cokernel is flat by the local flatness criterion, and the wedge map from that cokernel into its determinant is again fiberwise injective. Thus the finite degeneracy scheme is flat too.

The same argument applies in reverse to $L$ and its flat twists. Indeed the dual of the transform of an ample line of type $(1,N)$ pulls back under its polarization to $N$ copies of that line, up to a constant vector space. This gives semistability, sufficient for the bound $c_1(U)\cdot M\le kM^2/N<M^2$ on $S$ for $k<N$.

\subsubsection{The exact ambiguity of the marked inverse}
Write $\phi_M(x)=t_x^*M\otimes M^{-1}$, and fix $b_0\in X$ by
\[
             \mathcal P_{b_0}=M\otimes(\det\mathsf G_X(L))^{-1}.
\]
The determinants have the same numerical class. Indeed $\mathsf F_S M=V^\vee$ has Chern character $(N,-c_1(L),1)$, and Fourier inversion sends this to the character of $(-1)^*M$. On a surface the transform interchanges rank and degree-four component and preserves the middle degree as a graded piece. This gives $c_1(\det\mathsf G_X L)=c_1(M)$.

\begin{theorem}\label{par:etale}
The map $Z'\mapsto(\beta(Z'),-\sum Z')$ identifies $S^{[N-1]}$ with
\[
 \left\{(B,\delta)\in X^{[N-1]}\times S:
                    \sum B=b_0+\phi_M(\delta)\right\}.
\]
In particular the retained map is finite étale of degree $N^2$.
\end{theorem}
\begin{proof}
Transform $I_BL\otimes\mathcal P_{-\delta}$ back. By the rank bound above the result is a rank-one torsion-free sheaf. Its determinant is
\[
  t_{-\delta}^*\det\mathsf G_X(L)\otimes\mathcal P_{\sum B}.
\]
Indeed the determinant of $\mathsf F_X(L|_B)$ is $\mathcal P_{\sum B}$ by a filtration by points. Dualizing inverts the determinant of the restriction kernel complex, and twisting the input by $\mathcal P_{-\delta}$ translates the output by $-\delta$. Thus the determinant is $M$ precisely for the displayed sum condition. The Euler characteristic is one, so the output has the form $MI_{Z'}$ with $\operatorname{length} Z'=N-1$. Inversion and \eqref{par:rtrans} force $-\sum Z'=\delta$ and recover $B$. This proves bijectivity on geometric points. The map is proper and quasi-finite. Its target is smooth as a base change of the étale isogeny $\phi_M$, hence normal. In characteristic zero the finite bijection is birational and therefore an isomorphism. The polarization has kernel of order $N^2$.
\end{proof}

\par\smallskip\noindent\textbf{Interpretation.}\enspace
Translations by $\ker\phi_M$ preserve $B$ by translation equivariance of evaluation. They shift $\delta$ by $-(N-1)h=h$ for $h\in\ker\phi_M$. For two particles $\delta=-\delta_2$, so $B=b_0-\phi_M(\delta_2)$
with four choices of the retained particle. Ordering the retained
points in arbitrary rank multiplies the generic degree by $(N-1)!$,
as in Proposition~\ref{prop:dell-retained-degree}. These are choices when inverting $B$ alone. A parabolic bundle with its quotient already specifies which lift is meant. The ordering of the other particles is an independent marking.

\subsubsection{Completions at a collision}
Continue to assume Picard rank one. For a retained $Z'$ put $\delta=-\sum Z'$. Write $k_\delta$ for the skyscraper sheaf and $M|_\delta$ for the same sheaf with its one-dimensional coefficient.

\begin{theorem}\label{par:completion}
The centered extensions $Z'\subset Z$ of length $N$ are parametrized by the curves in $|L|$ containing $B=\beta(Z')$. The projective linear identification is induced, up to a scalar line, by
\begin{equation}\label{par:comp}
 \operatorname{Hom}_S(MI_{Z'},M|_\delta)\simeq H^0(X,I_B L).
\end{equation}
The projective dimension is zero if $\delta\notin\operatorname{supp}Z'$ and otherwise equals $\dim_\mathbb C\operatorname{soc}\mathcal O_{Z',\delta}$.
\end{theorem}
\begin{proof}
Every nonzero map on the left surjects and has kernel $MI_Z$ for a centered extension. Apply the contravariant equivalence $\mathsf G_S$. The skyscraper gives $\mathcal P_{-\delta}$ up to a constant line, so \eqref{par:rtrans} gives \eqref{par:comp}. The transformed sequence gives an injection
\[
 \mathcal P_{-\delta}\longrightarrow I_B L\otimes\mathcal P_{-\delta}
\]
whose cokernel is $\operatorname{coker} W_Z$. Locally lift the quotient generator of $E_Z/E_{Z'}$ and wedge its image with the retained columns. This is the same injection and its section is $\det W_Z$, independently of the lift.

At a collision let $R=\mathcal O_{S,\delta}$ with maximal ideal $\mathfrak m$ and $I=I_{Z',\delta}$. The dimension on the left is the minimal generator number of $I$. In a minimal free resolution of $R/I$ the ranks are $1,m,m-1$ in homological degrees $0,1,2$. The top Tor with the residue field is the socle by the two-variable Koszul resolution. Thus $m-1=\dim_\mathbb C(0:_{R/I}\mathfrak m)$ as claimed.
\end{proof}

\par\smallskip\noindent\textbf{Small ranks.}\enspace
For $N=2$ the point $\delta$ coincides with the retained particle precisely at a two-torsion point. The local ideal $(u,v)$ gives a pencil of completions. Its image $B$ is then a base point of $|L|$. The sixteen possible particles give four base points by Theorem~\ref{par:etale}. For $N=3$ a simple collision again gives a pencil. A length-two retained scheme supported at the missing point has local form $(u,v^2)$ and still gives a pencil. At $N=4$ the retained ideal $(u,v)^2$ has a two-dimensional socle in its quotient, and the completion space becomes a projective plane.

The new ambiguity concerns the curve through $B$. It is independent of the $N^2$ choices in Theorem~\ref{par:etale}. A fixed parabolic object specifies both $C$ and the lift.

\subsubsection{Marked and unmarked fibers}
For a smooth member $C$, the unmarked spectral sheaf in the dual evaluation convention is
\[
 i_*Q=\operatorname{coker}\mathbf W^\vee,\qquad Q=G^\vee\otimes\omega_C,\qquad
 \chi(Q)=-1,\quad \deg Q=N-1 .
\]
This follows by dualizing the elementary modification. The distinguished quotient picks a section of $Q\otimes\bar F_1$ with divisor $B$. In particular
\[
                Q=\mathcal P_\delta|_C\otimes\mathcal O_C(B).
\]
The degree-$N+1$ line $G$ and the degree-$(N-1)$ line $Q$ describe opposite conventions for the same modification. In the evaluation convention the triangle of restriction to $Z$ gives
$\mathsf F_S(MI_Z)[1]\simeq i_*Q$.

\par\smallskip\noindent\textbf{Fixing the center.}\enspace
For the compact comparison take the Picard-rank-one setting, with the symmetric representative and fixed origins of the unmarked correspondence \cite[\S5.1]{HM}. Fixed support and fixed Fourier determinant cut out a translate of the kernel of $\operatorname{Jac}(C)\to X$. Indeed adding a point to a divisor changes the determinant of its transform by the corresponding flat line. Taking differences gives the sum map. The kernel is connected since the inclusion of a smooth ample curve surjects on fundamental groups by Lefschetz. Its dimension is $g(C)-2=N-1$.

\par\smallskip\noindent\textbf{Keeping one mark.}\enspace
For fixed $C$ the space of pairs $(B,\delta)$ in Theorem~\ref{par:etale} with $B\subset C$ is a finite étale cover of $\operatorname{Sym}^{N-1}C$ of degree $N^2$. Theorem~\ref{par:completion} identifies its geometric points with centered nested pairs over $C$. This cover is connected. Indeed the sum map on $\operatorname{Sym}^{N-1}C$ already surjects on $\pi_1(X)$ on varying one point and fixing the others. Pullback along this cover preserves at least $g(C)=N+1$ independent holomorphic one-forms, obtained by summing one-forms on $C$ over the points of a divisor. Restricting to one varying point verifies independence. An Abelian variety of dimension $N-1$ has only $N-1$.

In rank two the unmarked compact fiber is elliptic. The support has genus three. The marked compact cover has genus $1+4(3-1)=9$. These are three distinct curves. In higher rank the same differential count rules out interpreting the compact marked cover as a Liouville torus.

%% file: sections/dell-parabolic-limits.tex
\subsubsection{The two families of glued surfaces}\label{par:family}
The preceding limits determine the equations of the supports. To take
the limit of the parabolic object we must also specify how its source,
target and spectral line pass through the double curve. Write
$B_a=\mathcal O_E([a]-[0])$, with multiplier $e^{2\pi i a}$
in the second period. Use $E_\alpha=\mathcal E_\alpha$,
$\lambda=e^{2\pi i y}$, $Z=e^{2\pi i z}$,
$v=t^{1-N/2}\lambda$ and $\theta_\omega(x)$ with
$\theta_\omega(\omega x)=-x^{-1}\theta_\omega(x)$.
Each limit has an elliptic base $E$ and normalization
$\rho:Y\to E$, a ruled surface with distinguished sections $E_0,E_\infty$.
We work in the centered chart with distinct particle lines and use
the regular supports specified below. In the next table $d$ denotes the degree of the normalized curve over $E$ and $m$ the number of nodes. The column marked identification gives the map from the infinity section to the zero section.
\begin{center}
\begin{tabular}{@{}clllcc@{}}
\toprule
Oval & Parameter & $Y$ off the sections & Identification & $d$ & $m$\\
\midrule
3 & $\omega\to0$ & $(z+\tau,t^{-1}\lambda)\sim(z,\lambda)$
 & $z\mapsto z-N\eta$ & $N$ & $1$\\
2 & $p\to0$ & $(t^{-N}Z,\omega v)\sim(Z,v)$
 & $v\mapsto v/t$ & $1$ & $N$\\
\bottomrule
\end{tabular}
\end{center}
Use $z\sim z+1$ in the first row. The two sections are glued by the indicated translation to form $X_0$. Near the double curve use $U=1/\lambda,\ V'=\omega\lambda$ or $U=1/Z,\ V'=pZ$. The local smoothing is $UV'=\omega$ or $UV'=p$ with one smooth base coordinate. These charts follow from the last two period generators in \eqref{eq:dell-spectral-lattice}. The logarithmic surface form descends to the dualizing line, with opposite residues on the two sections.

\par\smallskip\noindent\textbf{Picard group and cohomology.}\enspace
A flat line consists of a flat line pulled back from $E$ and a gluing isomorphism. Thus $\operatorname{Pic}^0(X_0)$ is an extension of $\operatorname{Pic}^0(E)$ by $\mathbb C^\times$. The normalization sequence subtracts the two boundary values. For a nontrivial base line all terms are acyclic. For the trivial base the subtraction on cohomology is $1-c$ if the gluing scalar is $c$. At $c=1$ we get dimensions $1,2,1$. The product of the connecting class from $H^0(E,\mathcal O_E)$ with a lift of the base $H^1$ generates $H^2$ by the projection formula for the connecting map. This proves the exterior-algebra assertion.

Here $L$ denotes the determinant of the descended target. The two
targets in Sections~\ref{par:hom3} and~\ref{par:hom2} show that the
pullback of $L$ has fiber degree $d$ and degree $m$ on each section. Its direct image splits into $d+1$ lines of degree $m$. The extreme coefficients are independent at the two sections. Taking the difference is surjective on global sections, so $h^0(X_0,L)=dm=N$ with higher cohomology zero.

\par\smallskip\noindent\textbf{Continuation of the form.}\enspace
The smooth character surfaces specialize to $(q+\tau,t^NP)\sim(q,P)$ at oval~3 and $(t\xi,\nu+\tau_\omega)\sim(\xi,\nu)$ at oval~2. The invariant form is respectively $dq\wedge d\log P$ and $d\log\xi\wedge d\nu$. The periods preserve these expressions. In the charts below the retained minors and their first derivatives converge. At transverse points away from the double curve the implicit function theorem therefore carries \eqref{par:sep} to the limit. This fixes the trace scale without assuming a compact relative Fourier equivalence.

On the open where the particles stay in the smooth groups these are relative phase spaces. The invariant forms are holomorphic on the relative tangent spaces. The relative Hilbert scheme and the sum map on this smooth locus give the translation projector of Theorem~\ref{par:poisson}. Near a nonreduced cluster the relative Hilbert form is the usual extension of the sum, in local surface Darboux coordinates with the degeneration parameter held fixed. The group law supplies the local $N$th roots by the implicit function theorem. This constructs a relative Poisson tensor on that open.

\subsubsection{Oval 3 from the upper modification}\label{par:hom3}
Write $\rho:Y=\mathbb P(\mathcal O\oplus B_{-\eta})\to E_\tau$,
where $\mathbb P$ parametrizes lines and $\lambda$ is the affine
coordinate in $B_{-\eta}$. Assume the $q_a$ are distinct on $E_\tau$.
Use $F=\bigoplus B_{-q_a}$, $D_P=\operatorname{diag}(P_a)$ and
\[
 \Xi_{ja}(z)=\vartheta\!\left[\begin{smallmatrix}1/2-(j+1)/N\\N/2\end{smallmatrix}\right]
                (z-Nq_a\mid N\tau),\qquad 0\le j<N.
\]
The degree-one rank-$N$ bundle $V_E$ is the pushforward of the first theta line under the cyclic elliptic isogeny $E_{N\tau}\to E_\tau$. In the theta row frames the surface matrix is
\[
 \mathbf W(z,\lambda)=\sum_{n\in\mathbb Z}(-\lambda)^n\omega^{n(n-1)/2}
                 \Xi(z-nN\eta)D_P^n .
\]
The terms $0,1$ survive on compact punctured charts. Write $A=\Xi(z)$, $B'=\Xi(z-N\eta)D_P$. The limiting morphism on $Y$ in the flat-source convention is
\[
        \rho^*F\xrightarrow{\ A-\lambda B'\ }\rho^*V_E(E_\infty).
\]
Indeed $A:F\to V_E$, $B':F\otimes B_{-\eta}\to V_E$ by the theta multipliers. These twists determine the extension to both sections.

\par\smallskip\noindent\textbf{Gluing and the pole.}\enspace
Reindexing gives $\mathbf W(z-N\eta,\omega\lambda)=-\lambda^{-1}\mathbf W(z,\lambda)D_P^{-1}$. In the infinity frame the value of $U\mathbf W$ at the seam is $-\Xi(z-N\eta)D_P$. Source and target therefore glue by $D_P$ and $-\mathrm{id}$, respectively. In fact $U\mathbf W$ has the convergent expansion
\[
 \sum_n(-1)^n U^{(n-1)(n-2)/2}(V')^{n(n-1)/2}
                         \Xi(z-nN\eta)D_P^n .
\]
The exponents are nonnegative. The Gaussian bound in $n$ dominates the theta growth on a sufficiently small bidisc. On the double curve the determinant is proportional to
$\theta(z-N\eta)$ by the alternating theta determinant, so it has
a simple zero at $z=N\eta$. Eliminating $z$ gives a node on the central curve, with a line cokernel by elimination of a unit minor. The parabolic line glues by the restriction of $D_P$.

\par\smallskip\noindent\textbf{Cohomology and rigidity.}\enspace
For any flat source, the two coefficients of a column upstairs belong to one-dimensional spaces, by projection to the degree-one theta line on the elliptic cover. Each has zero higher cohomology. Subtracting boundary values identifies one coefficient with the translated other, surjectively. The result is $h^0=1$ and $H^{>0}=0$ downstairs. The target is simple because $V_E$ is simple by the transitive action on its distinct translates after pullback. These calculations verify the target conditions without postulating the pencil.

\par\smallskip\noindent\textbf{A smooth normalized example in every rank.}\enspace
At $\eta=0$ the characteristic section below factors as $\theta(z)\prod_a(1-\lambda P_a)$. For distinct $P_a$ this is a connected union with $N$ ordinary crossings. Put $f(\lambda)=\prod_a(1-\lambda P_a)$. At each crossing $(0,P_a^{-1})$ the coupling derivative equals $-\theta'(0)\lambda f'(\lambda)\ne0$, since coefficient derivatives multiply $\theta(0)$. Hence all crossings smooth for general small nonzero $\eta$. Compactness excludes new singularities elsewhere.

\subsubsection{The ordinary elliptic Ruijsenaars system}
The alternating theta determinant identity applied to each subset of shifted columns gives
\begin{align*}
 \det(\mathrm{id}-\lambda A^{-1}B')
 &=\frac{F(z,\lambda)}{\theta(z)},\qquad
 F(z,\lambda)=\sum_{k=0}^N(-\lambda)^k H_k\theta(z-k\eta),\\
 H_k&=\sum_{|I|=k}\prod_{a\in I}P_a
          \prod_{a\in I,\,b\notin I}
          \frac{\theta(q_a-q_b+\eta)}{\theta(q_a-q_b)} .
\end{align*}
Here $F(z,\lambda)$ denotes the characteristic section, distinct from the bundle $F$ above. We have $H_0=H_N=1$. Thus $A^{-1}B'$ is the eRS Lax matrix in the intertwiner frame and $\lambda^{-1}$ is its eigenvalue. The endpoints are $P_+=(0,0)$ and $P_-=(N\eta,\infty)$. Take $N\eta\ne0$ on the base and assume a smooth integral normalized curve $\widetilde C$. Its class has self-intersection $2N$ and intersects the anticanonical boundary twice. Adjunction gives genus $N$.

\par\smallskip\noindent\textbf{The spectral line and a reverse construction.}\enspace
Twist the pencil by $-E_\infty$ and call its cokernel on $\widetilde C$ $G'$. The pullback of the original quotient line is $G'(P_-)$. Acyclicity of $\mathcal O_{\mathbb P^1}(-1)$ and restriction at the sections give
\[
 \rho_*G'=V_E,\quad \rho_*(G'(-P_+))=F,\quad
 \rho_*(G'(-P_-))=F\otimes B_{-\eta}.
\]
Indeed the two kernels in $V_E$ are determined by the values of
the pencil at $0$ and $\infty$. Their inclusions are $A$ and $B'$,
with the sign at infinity absorbed in the source frame. The section $\lambda$ has divisor $P_+-P_-$ with twist $\rho^*B_{-\eta}$. Since $K_Y=-E_0-E_\infty$, the line of the particle construction is
\begin{equation}\label{par:BA}
 \mathcal M=G'(-P_+)=\omega_{\widetilde C}\otimes\ell|_{\widetilde C}
       =\omega_{\widetilde C}(-B)\otimes\rho^*B_{-q_1} .
\end{equation}
Here a restriction to the normalization means pullback. In fact
$\ell|_{\widetilde C}=G'(P_-)\otimes\mathcal O_{\widetilde C}(-\widetilde C)$,
and adjunction cancels the twist by the curve and subtracts both
endpoints. The last equality uses the projection of $\ell$ to the
distinguished factor, with $B$ away from the node.

Conversely, on a curve of the displayed form with $H_0=H_N=1$,
assume $\rho_*\mathcal M=F$ splits into distinct flat lines of product one and the elementary extension $F\subset\rho_*\mathcal M(P_+)$ has nonzero residue component in every summand. The diagonal torus identifies this extension with $A$ since every $N-1$ theta columns are independent at $0$. This follows by adjoining a fresh column and avoiding the single extra center zero. Each column of the second inclusion lies in a one-dimensional Hom space, hence equals the corresponding shifted column times $P_a$. Multiplication by $\lambda$ compares the two inclusions on the
generic fiber of $\rho$. Thus the recovered pencil has characteristic
section $F(z,\lambda)$ after normalization at $\lambda=0$. The
coefficient at infinity fixes $\prod_a P_a=1$. The gluing of the
parabolic object then follows from the prescribed source and target
identifications.

Section~\ref{sec:ers-prym} identifies the two matrices explicitly
and recovers the ordered Baker-Akhiezer marking.
\subsubsection{Oval 2 from the upper modification}\label{par:hom2}
Let $p\to0$ and put $h=1-N/2$, $v=t^h\lambda$, $Z=e^{2\pi iz}$, with powers defined by the additive lifts. For each $j\in\mathbb Z$ use the row
\[
 R_j(v)_a=\xi_a^j\theta_\omega(P_a t^j v).
\]
Expand each entry of $\Xi$ in its integer Fourier index $m$.
Use the row and column normalizations of
Proposition~\ref{prop:apexnew-rows} with $c=0$. The normalized row of the full matrix is
\[
 W_j=\sum_{m\in\mathbb Z}(-1)^{Nm}p^{a_j(m)}Z^m R_{j-Nm}(v),
 \qquad a_j(m)=N m(m-1)/2+(N-1-j)m .
\]
For $0\le j<N-1$ only $m=0$ survives. For $j=N-1$ the terms $0,1$ survive. On the half-period chart $Z=p^{1/2}Z_0$ only $0$ survives in every row. On the fixed chart the limiting matrix has rows
\[
       R_0,\ldots,R_{N-2},\qquad R_{N-1}+(-1)^NZR_{-1}.
\]
In the seam coordinates $U=1/Z$, $V'=pZ$, multiply the last row by $U$. The exponents become $a_j(m)-m+\delta_{j,N-1}$ and $a_j(m)$, both nonnegative. Quadratic decay gives normal convergence with derivatives, as at oval~3. At the seam the final row becomes $(-1)^N R_{-1}$.

\par\smallskip\noindent\textbf{The actual bundles.}\enspace
Over $E_{\tau_\omega}$ write $F_a$ and $\mathcal L_j$ for the
lines with multipliers $P_a$ and $-t^{-j}/v$ under $v\mapsto\omega v$.
Here the $\mathcal L_j$ label target summands, independently of the
oper filtration. On $Y$ the source is $\rho^*(\bigoplus F_a)$ and the target is
\[
 \bigoplus_{j=0}^{N-2}\rho^*\mathcal L_j\ \oplus\
                   \rho^*\mathcal L_{N-1}(E_\infty).
\]
The period $(Z,v)\mapsto(t^{-N}Z,\omega v)$ verifies these multipliers. From infinity at $v$ to zero at $v/t$ the source glues by $\operatorname{diag}(\xi_a^{-1})$. The target glues by $(w_0,\ldots,w_{N-1})\mapsto((-1)^Nw_{N-1},w_0,\ldots,w_{N-2})$, by the row formula. A column has $N+1$ independent coefficients on the normalization. Matching gives $N$ independent equations along this chain, fixing the coefficients up to scale. All component base degrees are one, so the normalization sequence gives the vanishing of higher cohomology. For the simplicity assertion assume $t$ is non-torsion on the elliptic base, so the row lines are distinct. A map into the last summand from any earlier row would have coefficients in the nontrivial flat ratios with $\mathcal L_{N-1}$ and $\mathcal L_{-1}$. The reverse map has negative fiber degree. Only diagonal endomorphisms survive, and gluing forces a scalar.

\subsubsection{The dual Hamiltonians and the elliptic oper}
Write $D(v)=\det(R_0,\ldots,R_{N-1})$ with the listed vectors as rows. Since $R_{j-1}(v)=R_j(v/t)\operatorname{diag}(\xi_a^{-1})$ and $\prod\xi_a=1$, the fixed-chart determinant is
\[
                 D(v)-ZD(v/t),\qquad
 D(\omega v)=(-1)^Nv^{-N}t^{-N(N-1)/2}D(v).
\]
The center fixes the product of its $N$ zeros $\rho_i$ modulo $\omega^\mathbb Z$. Assume they are simple and disjoint from their $t$-translates. The curve on $Y$ is the graph $Z=D(v)/D(v/t)$. The pairs $(\infty,t\rho_i)$ and $(0,\rho_i)$ are glued. The derivative of the determinant along the base is nonzero at each identification. Elimination of the base coordinate in the local family gives $UV'=p$ at each node. A unit minor gives a line cokernel there.

\par\smallskip\noindent\textbf{Normalization of the dual current.}\enspace
On the chart with distinct $\xi_a$, write
$\Delta(\xi)=\prod_{a<b}(\xi_b-\xi_a)$ for the Vandermonde in this paragraph. Multilinearity gives
\[
 \frac{D(v)}{\Delta(\xi)}=\sum_{k\in\mathbb Z}(-v)^k\mathcal O_k,\qquad
 \mathcal O_k=\sum_{\sum n_a=k}
 \omega^{\sum n_a(n_a-1)/2}\prod_aP_a^{n_a}
 \frac{\Delta((\xi_a t^{n_a})_a)}{\Delta(\xi)} .
\]
Each odd theta interaction in the DELL Fourier coefficient gives the corresponding Vandermonde ratio times $t^{-(n_a+n_b)/2}$ as $p\to0$. Thus where the zero mode is nonzero
\[
              \left.\frac{O_k}{O_0}\right|_{p=0}
               =t^{-(N-1)k/2}\frac{\mathcal O_k}{\mathcal O_0}.
\]
The center factor tends to $t^{k/2}(1-Zt^{-k})/(1-Z)$. Their product explains $v=t^{1-N/2}\lambda$. This retains the zero mode in the dual elliptic Ruijsenaars normalization.

\par\smallskip\noindent\textbf{The ordinary elliptic difference flag.}\enspace
The proper row kernels come from $R_0,\ldots,R_{k-1}$ on both charts. In the dual bundle the initial covector is the column $(\theta_\omega(P_a v))_a$, with transport $\operatorname{diag}(\xi_a)$ and step $v\mapsto tv$. In $x=v^{-1}$ this is the $t^{-1}$ step of oval~2. The half-period chart gives the top wedge $D$, while the fixed chart keeps the scalar $Z$ needed for the marked point. The independent flat parameter of the Felder-Varchenko construction is not specified by a node.

\par\smallskip\noindent\textbf{A regular graph in every rank.}\enspace
Write $v=e^{2\pi i s}$. At $\eta=0$ the roots of a determinant on a set $I$ of columns and its first $|I|$ rows are $s_a=-\nu_a$ for $a\in I$. For distinct generic $P_a,\xi_a$ they are simple. The derivative of $s_a$ with respect to $\eta$ at zero equals
\[
        -\xi_a\sum_{l\in I\setminus\{a\}}(\xi_a-\xi_l)^{-1}.
\]
Indeed only the zero column contributes to the derivative, and its row factor $j$ differentiates the Vandermonde column by $\xi_a\partial_{\xi_a}$. Adding column one to the retained set changes this slope by $-\xi_a/(\xi_a-\xi_1)$, neither zero nor $-1$. Thus the retained roots avoid both the full roots and their translates for general small nonzero step.

\par\smallskip\noindent\textbf{The cyclic field.}\enspace
In the finite-cover frame let $J_{\rm ch}=\operatorname{diag}(1,\zeta,\ldots,\zeta^{N-1})$, with $\zeta$ a primitive $N$th root. The surface field is $\operatorname{adj}(\mathbf W)J_{\rm ch}\mathbf W$ with the character twist of the cover. At oval~3 the target gluing is scalar and commutes with $J_{\rm ch}$. At oval~2, if $B_0$ denotes the cyclic target gluing of Section~\ref{par:hom2}, then $J_{\rm ch}B_0=\zeta B_0J_{\rm ch}$. The character twist is consequently present in the gluing itself. The parabolic lowering follows from $\mathbf W\operatorname{adj}(\mathbf W)=\det(\mathbf W)\mathrm{id}$ in both charts.

The nodal identifications and their Poisson brackets are computed in
Section~\ref{par:glueform}. This construction requires invertibility of
the spectral sheaf at the nodes and the stated regularity of the
markings. It does not compactify the space of all flags.

%% file: sections/quantum-dell-schur.tex
\subsubsection{Quantum commutativity at \(t=q_{\rm s}\)}
\label{sec:dell-equal-shift}
Let $Q=q_{\rm s}$ be the quantum shift, independent of $p$ and $\omega$.
On the multiplicative position cover write
\[
 \Delta_p(x)=\prod_{a<b}(-x_b)\Theta_p(x_a/x_b).
\]
The factor $-x_b$ fixes the monic normalization $\Delta_0(x)=\Delta(x)$.
For an integer vector $n$ let $t^n x=(t^{n_a}x_a)_a$. At every coupling
the coefficient $F(n;x)$ in \eqref{eq:qup-dell-current} is exactly
$\Delta_p(t^n x)/\Delta_p(x)$. We work away from its poles and read
the mode expansions coefficientwise in $\omega$.

\begin{theorem}\label{thm:dell-quantum-equal-shift}
At $t=Q$ the full quantum DELL current satisfies
\begin{equation}\label{eq:dell-equal-shift-conjugation}
 \mathcal D_{p,\omega}(z)=
 \Delta_p(x)^{-1}\left(\prod_{a=1}^N\Theta_\omega(zT_a)\right)\Delta_p(x).
\end{equation}
For every $N$ all its modes $D_r$ commute. The normalized Hamiltonians
$H_r=D_0^{-1}D_r$ commute as well, with both elliptic parameters present.
The assertion for the normalized Hamiltonians applies also in the
original KS frame \eqref{eq:qup-dell-gauge}.
\end{theorem}
\begin{proof}
At $t=Q$ the numerator of $F(n;x)$ is $T^n\Delta_p(x)$. Thus the
entire weighted translation $F(n;x)T^n$ is the conjugate of $T^n$ by
the same multiplication operator for every positive or negative shift.
Summing in the independent indices $n_a$ gives
\eqref{eq:dell-equal-shift-conjugation}. The Laurent coefficients of
the product belong to the commutative algebra of constant-coefficient
translations completed in $\omega$. The constant mode is $1+O(\omega)$,
so its inverse belongs to that algebra. In the original frame the common
left factor cancels in each quotient, leaving only a scalar per mode.
\end{proof}

For example, for distinct integers $\ell_1,\ldots,\ell_N$ the symmetric
meromorphic function
\[
 \Psi_\ell(x)=\frac{\det[x_a^{\ell_b}]_{a,b=1}^N}{\Delta_p(x)}
\]
has scalar current $\prod_b\Theta_\omega(zQ^{\ell_b})$. Each term of
the alternant has the same unordered set of shift eigenvalues.
The normalized energies are the signed modes of this scalar current
divided by its constant mode. The total shift acts by
$Q^{\sum_b\ell_b-\binom N2}$ on the quotient. These formulas give
states on the cover. A Hilbert space or period condition can impose
further restrictions on them. At $\omega=0$ the conjugation reduces
to that for ordinary eRS, and at $p=0$ the determinant quotient
is the usual Schur character for $\ell_b=\lambda_b+N-b$.

The same conjugation in two sets of variables also gives a scalar
bispectral kernel at this coupling. On compatible logarithmic covers,
take $Q\ne1$ and set
\begin{equation}\label{eq:dell-full-schur-kernel}
 \Psi(x,a)=\frac{\det[\exp(\log x_i\,\log a_j/\log Q)]_{i,j=1}^N}
                  {\Delta_p(x)\Delta_\omega(a)} .
\end{equation}
After shifting an $x_i$ by $Q$, each term of the determinant gains its
assigned $a_j$. Shifting an $a_j$ gives the assigned $x_i$.
Consequently $\mathcal D^{(x)}_{p,\omega}(z)$ has scalar current
$\prod_i\Theta_\omega(za_i)$ on this wave, and
$\mathcal D^{(a)}_{\omega,p}(z)$ has scalar current
$\prod_i\Theta_p(zx_i)$. This exchanges both elliptic parameters in
arbitrary rank at $t=Q$. It gives no extension to a fixed nonzero
classical interaction as $Q\to1$.

%% file: sections/quantum-dell-laumon-special.tex
\subsubsection{Two specializations of the affine Laumon wave}
\label{sec:dell-equal-shift-laumon}
At $t=Q=q_{\rm s}$ one can compute the defect wave itself. We use
the full flag and the chamber of \cite[(4.11)--(4.14), version 3]{KS}.
Keep the framing and rotation characters generic in the localization formula,
specialize the adjoint mass
$Q_m=Q/t$ to one, and then take the stationary limit. Let
$x^\ell=\prod_i x_i^{\ell_i}$ be the leading chamber character, so that
$a_i/a_{i+1}=Q^{1+\ell_{i+1}-\ell_i}$. Nonintegral exponents are
understood on the logarithmic cover.

\begin{proposition}\label{prop:dell-equal-shift-laumon}
With this specialization the defect wave solves \eqref{eq:qup-dell-pencil}
in every rank, to all orders in $p$ and $\omega$. With empty
fixed point of weight one, the bulk-normalized wave is
\begin{equation}\label{eq:dell-equal-shift-laumon-product}
 \mathcal Z_a(x)=x^\ell
 \prod_{i<j}\prod_{m\ge0}
 \frac{1}{(1-p^m x_i/x_j)(1-p^{m+1}x_j/x_i)} .
\end{equation}
Its total shift character is $Q^{\sum_i\ell_i}$. Writing $[z^0]$ for the constant Laurent coefficient, its normalized
spectral current is
\[
 \mathcal E_a(z)=
 \frac{\prod_{i=1}^N\Theta_\omega(zQ^{\ell_i+i-1})}
      {[z^0]\prod_{i=1}^N\Theta_\omega(zQ^{\ell_i+i-1})}.
\]
\end{proposition}
\begin{proof}
An invariant tangent weight $y$ contributes
$\vartheta(Q_m/y\mid\omega)/\vartheta(y\mid\omega)$ to the full
defect localization formula. At $Q_m=1$ this is $-1$ by odd inversion.
The projected tangent dimension is $2\sum_i k_i$, where $k_i$ counts
boxes of color $i$. Indeed, in the tangent character
\cite[(4.3), (4.11)]{KS} the term proportional to $(1-q_1)V V^*$ has zero
dimension after projection because the first plane rotation carries
trivial color. Each framing color has multiplicity one, so the two
framing terms each contribute $\sum_i k_i$. The total sign is thus
positive at every fixed point. The same argument in the bulk gives
the sign $(-1)^{2Nk}=1$ at charge $k$. Both series are now independent
of the second rotation parameter before its stationary limit.

Write $u_i=x_i/x_{i+1}$ for $i<N$ and $u_N=p x_N/x_1$, with cyclic
indices. Each row has constant color, and the color advances by
one down a column. Thus a horizontal pair in the first row contributes
$u_i^2$, whereas a vertical pair starting there contributes $u_i u_{i+1}$.
A column of height $d$ contributes $u_i\cdots u_{i+d-1}$. The
multiplicities of the column heights are arbitrary, so the full defect sum before bulk division is
\[
 \prod_{i=1}^N\prod_{d\ge1}(1-u_i\cdots u_{i+d-1})^{-1}.
\]
For $d=mN$ the monomial is $p^m$. These factors give precisely the
bulk sum $\prod_{m\ge1}(1-p^m)^{-N}$, the generating function for
$N$ ordinary partitions. Each remaining interval goes between
distinct colors. For $i<j$ the intervals from $i$ to $j$ give
$p^m x_i/x_j$, and those from $j$ to $i$ give $p^{m+1}x_j/x_i$,
with $m\ge0$. This proves \eqref{eq:dell-equal-shift-laumon-product}
as a series in the sector fugacities.

By the Jacobi triple product and our definition of $\Delta_p$,
\[
 \Delta_p(x)\mathcal Z_a(x)
 =\left(-\prod_{m\ge1}(1-p^m)\right)^{\binom N2}
    \prod_{i=1}^N x_i^{\ell_i+i-1}.
\]
The conjugation \eqref{eq:dell-equal-shift-conjugation} now gives the
displayed scalar current. Its constant mode is $1+O(\omega)$ and is
invertible. The factors multiplying $x^\ell$ in
\eqref{eq:dell-equal-shift-laumon-product} depend only on position
ratios, which gives the central character.
\end{proof}

The proposition proves the generic chamber statement on the
equal-coupling locus. A resonant partition specialization with
nonzero $p$ requires its own limiting argument.

There is a second specialization for generic framing. At $t=1$ the
stationary defect wave reduces to its leading monomial, in every rank
and for both elliptic parameters. To see this, take any fixed point of
positive instanton charge. Translating the first ADHM matrix by a
scalar preserves the ADHM equation and the color grading. Its tangent
direction survives the gauge quotient since it changes the trace by
that scalar times the charge. This gives an invariant tangent weight
$y=q_1=Q$, the rotation character of the defect plane. The same
translation exists in the bulk. Now $Q_m=Q$, so every nonempty
diagram has a vanishing numerator $\vartheta(1\mid\omega)$ at generic
framing and generic rotations. Only the empty diagram survives in
either series, already before the stationary limit. All position
factors in \eqref{eq:qup-dell-current} equal one at $t=1$. Thus
$\mathcal Z_a=x^\ell$ solves the pencil with scalar current
\[
 \mathcal E_a(z)=
 \frac{\prod_i\Theta_\omega(zQ^{\ell_i})}
      {[z^0]\prod_i\Theta_\omega(zQ^{\ell_i})}.
\]

%% file: sections/quantum-dell-deformation.tex
\subsubsection{Expansion about equal coupling and shift}
\label{sec:dell-coupling-expansion}
Put $Q=q_{\rm s}$ and write $t=Qe^\epsilon$, keeping both elliptic
parameters. At any fixed order in $\epsilon$ one can reduce the
commutator calculation to a finite range of particle numbers.

\begin{proposition}\label{prop:dell-coupling-rank-reduction}
Let $d\ge1$. If the normalized KS Hamiltonians commute modulo
$\epsilon^{d+1}$ for every particle number at most $d+1$, they commute
modulo $\epsilon^{d+1}$ in every rank. In particular, for every $N$
and every pair of modes,
\begin{equation}\label{eq:dell-linear-coupling-commutator}
 [H_r,H_s]\big|_{t=Qe^\epsilon}=O(\epsilon^2).
\end{equation}
The coefficients are formal in $\omega$ and meromorphic in the
positions and the position elliptic parameter wherever the theta
quotients are defined.
\end{proposition}
\begin{proof}
Conjugate the current by multiplication by $\Delta_p(x)$,
as at $t=Q$. In a summand with shift $T^n$, let the pair $i<j$
have its own formal parameter $\epsilon_{ij}$. Its contribution to
the conjugated coefficient is
\[
 e^{\epsilon_{ij}n_j}
 \frac{\Theta_p(e^{\epsilon_{ij}(n_i-n_j)}Q^{n_i-n_j}x_i/x_j)}
      {\Theta_p(Q^{n_i-n_j}x_i/x_j)} .
\]
Setting all $\epsilon_{ij}=\epsilon$ recovers the conjugated KS
current exactly. At $\epsilon_{ij}=0$ the displayed factor is one.
At fixed $\omega$ degree all shift sums are finite, and the zero
mode is invertible as a formal series in $\omega$.

Partition the particle indices into blocks. Set
$\epsilon_{ij}=\epsilon$ within each block and $\epsilon_{ij}=0$ across
blocks. Denote the conjugated current of a block $B$ by
$\mathcal D_B(z)$ and its zero mode by $D_{B,0}$. On this
specialization the full current is $\prod_B\mathcal D_B(z)$.
Operators on distinct blocks commute. Therefore the full current can
be written
\[
 \left(\prod_B D_{B,0}\right)J(z),\qquad
 J(z)=\prod_B\bigl(D_{B,0}^{-1}\mathcal D_B(z)\bigr).
\]
Its left-normalized current is $([z^0]J(z))^{-1}J(z)$, since the
left factor cancels. Whenever the normalized coefficients on each
block commute modulo $\epsilon^{d+1}$, so do the coefficients of
$J(z)$, its zero-mode inverse, and the normalized full current.
For this argument the rank hypothesis on the relative Hamiltonians
suffices because the remaining modes follow from the central simultaneous
shift and the Fourier recurrence in each block. A singleton block is
a single constant-coefficient theta function of a shift.

Consider the multivariate Taylor series of a fixed commutator and
fix a total degree $k\le d$. For each monomial draw an edge $ij$ when
$\epsilon_{ij}$ occurs with positive exponent. Group its coefficient
according to the partition of the indices into connected components,
counting isolated vertices as singletons. Under the block
specialization for a partition $\pi$, the coefficient of $\epsilon^k$
is the sum of the groups whose component partitions refine $\pi$.
If every block of $\pi$ has size at most $d+1$, the preceding
factorization and the rank hypothesis make this sum zero.
Induction from the finest partition shows that each individual group
indexed by such a $\pi$ is zero, since every proper refinement again
has blocks of size at most $d+1$. A graph with at most $k$ edges has
at most $k+1$ vertices in any connected component. This accounts for
all groups in degree $k$. Setting every $\epsilon_{ij}=\epsilon$ and
undoing the conjugation proves the reduction.

For $d=1$ only blocks of size one or two occur. In two particles, the
normalized modes are generated by the single relative Hamiltonian and
the commuting total shift. The Fourier recurrence gives this assertion
at every coupling. These blocks therefore satisfy the hypothesis,
giving \eqref{eq:dell-linear-coupling-commutator}.
\end{proof}
The same reduction holds about $t=1$. Write $t=e^\epsilon$ and use the
original current. The fraction for a pair now has $x_i/x_j$ in place
of $Q^{n_i-n_j}x_i/x_j$ in its numerator and denominator before the
perturbation. It again becomes one when the pair parameter is zero.
The proof by blocks gives $[H_r,H_s]=O(\epsilon^2)$ at this second
specialization as well.

%% file: sections/dell-shift-quasiperiod.tex
\paragraph{Quasiperiodicity in the quantum shift.}
Fix $0<|p|<1$. Let $c_{rs;k,l}(Q;x)$ be the coefficient of
$\omega^k T^l$ in $[H_r,H_s]$, with $T^l$ retained as a shift label.
Put $|n|=\sum_i n_i$ and
$B(m,n)=\sum_{i<j}(m_i-m_j)(n_i-n_j)=N\sum_i m_i n_i-|m|\,|n|$.
Then
\begin{equation}\label{eq:dell-q-period-commutator}
 c_{rs;k,l}(pQ;x)=
 t^{Nk+\{N(r+s)-r^2-s^2-B(l,l)\}/2}\,c_{rs;k,l}(Q;x).
\end{equation}
Indeed, expand each $D_0^{-1}$ geometrically. In a word with successive
shifts $n_j$, the $n_j$ sum to $l$, their windings sum to $k$, and their
degrees are $r,s$ and zeros. Theta quasiperiodicity of the shifted
position factors in \eqref{eq:qup-dell-current} gives the multiplier
$t^{-\sum_{i<j}B(n_i,n_j)}$ under $Q\mapsto pQ$. Since
$\sum_j B(n_j,n_j)=N(2k+r+s)-r^2-s^2$, bilinearity gives
\eqref{eq:dell-q-period-commutator}. The multiplier is independent of
$Q$, so the coefficient is a meromorphic section of degree zero on
the elliptic curve of shifts. Left multiplication by $D_0$ gives the
same multiplier, since each shift in $D_0$ has total degree zero.

%% file: sections/quantum-dell-full-commutativity.tex
\subsubsection{Proof of quantum commutativity for the full DELL current}
\label{sec:dell-full-quantum}
\dellproofanchor{thm:dell-full-quantum}{proof:dell-full-quantum}
For $N=4$ and $s=2$, the coefficient of the shift $(2,1,0,0)$ at the
first possible nonzero order of $[H_1,H_2]$ has at most two simple poles
on the elliptic curve of $Q$, at $x_3/x_1$ and $x_4/x_1$ modulo
$p^{\mathbb Z}$. The lower-rank result gives a zero of order at least
three at $Q=t$, so this degree-zero section vanishes.

We first bound the support at the earliest order where commutativity
could fail. This step applies separately to each subset of particles.

\input{sections/quantum-dell-first-support}

\paragraph{The poles of a single shift coefficient.}
For $m$ in the support of $[\omega^k]R_{rs}$ consider the coefficient
of $T^m$ as a meromorphic function of $Q$ at fixed generic $x,t,p$.
It is a meromorphic section of a degree-zero line bundle on
$\mathbb C^\times/p^{\mathbb Z}$. In fact, by
\eqref{eq:dell-q-period-commutator}, its multiplier at $Q\mapsto pQ$
is a scalar independent of $Q$. The calculation applies to $R_{rs}$
as written since every word has the same net shift, the same winding,
and end modes of degrees $r,s$.

\begin{lemma}[Regularity and the poles of a shift coefficient]\label{lem:dell-shift-collision-pole}
\leavevmode
\begin{enumerate}
\item At a generic point of $Q^a x_i/x_j=1$, with $a\in\mathbb Z$ and
$i<j$, every finite product of raw mode coefficients acts regularly
on symmetric Laurent polynomials. In particular
$[\omega^k]R_{rs}f$ is regular there for every such $f$.
\item A coefficient of $T^m$ in $[\omega^k]R_{rs}$ can have poles
only at $Q^a x_i/x_j\in p^{\mathbb Z}$. Along any one such divisor
it has at most a simple pole, and is regular unless the support of the
operator also contains the distinct shift $m'$ obtained by replacing
\[
             (m_i,m_j)\longmapsto(m_j+a,m_i-a).
\]
\end{enumerate}
\end{lemma}
\begin{proof}
\emph{Regularity at the translated diagonals.}
Induct on the number of raw mode coefficients in a product, starting
with a symmetric Laurent polynomial. At each stage the result is
symmetric, since each raw mode preserves symmetry. At the generic
point of $Q^a x_i/x_j=1$, a summand of the next raw mode evaluates
its input on another translated diagonal, with exponent
$a-(n_i-n_j)$ for a shift $T^n$. The induction hypothesis gives
regularity at each of the finitely many evaluations. If $a\ne0$,
the denominator $\Delta_p(x)$ of the raw mode is nonzero there at
generic parameters. If $a=0$, it has a simple zero along $x_i=x_j$.
After multiplying by $\Delta_p(x)$ the output is holomorphic there
and alternating, so it vanishes along $x_i=x_j$. This cancels the
denominator and completes the induction. At fixed winding the
geometric expansion of $D_0^{-1}$ gives a finite sum of such products,
proving the last assertion of part~(1).

\emph{Interpolation for one shift.}
The denominators in the finite sum of words give the list of possible
divisors in part~(2). First take $Q^a x_i/x_j=1$. At a generic point
the unordered configurations $Q^m x$ and $Q^l x$ can agree for $l\ne m$
only when $l=m'$ as in the statement. In that case the difference
between the sums of their coordinates is
\[
             (Q^{m_i}-Q^{m_j+a})(x_i-Q^{-a}x_j).
\]
The prefactor is nonzero, so the two configurations separate to first
order transverse to the divisor. Choose a symmetric polynomial $g$
whose values separate all the distinct unordered configurations and
preserve this simple splitting at every reflected pair. Such a choice
exists among generic linear combinations of the elementary symmetric
polynomials, since those polynomials separate unordered configurations
and their first member gives the displayed difference.

If the support has size $L$, evaluate the operator on
$1,g,\ldots,g^{L-1}$. These values are regular by part~(1).
Lagrange interpolation for the coefficient of $T^m$ uses the
denominator
\[
             \prod_{l\ne m}\bigl(g(Q^m x)-g(Q^l x)\bigr),
\]
where $l$ ranges over the other shifts in the support. At most one
factor vanishes, and it then has a simple zero. Without the distinct
partner the denominator is a unit. This proves the two pole assertions
on $Q^a x_i/x_j=1$.
Under $x_i\mapsto px_i$ each word with net shift $m$
is multiplied by $t^{r+s-Nm_i}$, by the quasiperiodicity of its
position factors. The same order bound holds at every period translate.
No additional pole arises on varying $Q$ for fixed generic positions.
\end{proof}

\begin{proof}[Proof of Theorem~\ref{thm:dell-full-quantum}]
We induct on particle number. The one-particle case is empty.
For two particles there is one relative mode and the central
simultaneous shift. Suppose the result holds for every smaller rank
and let $N\ge3$. Proposition~\ref{prop:dell-coupling-rank-reduction}
with $d=N-2$ then gives
\begin{equation}\label{eq:dell-rank-forced-zero}
 [H_r,H_s]\big|_{t=Qe^\epsilon}=O(\epsilon^{N-1})
 \quad\text{to every order in }\omega .
\end{equation}
The same holds after multiplication on the left by $D_0$.
The coefficients are regular at generic points of the divisor $t=Q$.
Thus \eqref{eq:dell-rank-forced-zero} is also a zero of order at least
$N-1$ when $t$ is held fixed and $Q$ varies.

The ordinary elliptic Ruijsenaars theorem \cite{HasegawaRS} supplies commutativity at
$\omega=0$. Suppose inductively that all pairs commute modulo
$\omega^k$. Apply Lemma~\ref{lem:dell-first-hypersimplex} with $r=1$
and $2\le s<N$. Consider first a shift with one entry $2$, $s-1$
entries $1$, and $N-s$ entries $0$. Apart from interchanging two
entries at $a=0$, the only reflection in
Lemma~\ref{lem:dell-shift-collision-pole} that stays in the permitted
support replaces $(2,0)$ by $(1,1)$, or does so with the coordinates
reversed. Splitting a different pair $(1,1)$ would introduce a
second $2$. Hence there is at most one pole in $Q$ per zero entry.
The exponent $a$ there is $1$ or $-1$, so each such equation gives
one point on the elliptic curve of $Q$. The $a=0$ divisors concern the
positions only and are avoided at fixed generic $x$.
The coefficient is therefore a degree-zero section with at most
$N-s$ simple poles. Equation~\eqref{eq:dell-rank-forced-zero} gives
at least $N-1$ zeros counted with multiplicity. Since
\[
                        N-s<N-1,\qquad 2\le s<N ,
\]
the section vanishes identically. This removes every shift of the
first type. For the remaining binary shifts the only distinct
reflections within their support transpose a $0$ and a $1$ with
$a=0$. Their coefficients have no poles in $Q$ and still vanish
at $Q=t$. They too are zero. We have proved
$[H_1,H_s]=0\bmod\omega^{k+1}$ for every $s$.

It remains to justify using the induction hypothesis for \emph{all}
pairs at the next order. Work temporarily over the double formal
expansion at $p=\omega=0$ on symmetric Laurent polynomials. Each
coefficient of a raw mode preserves this space. Indeed, after
multiplication by $\Delta_p$ its output is alternating coefficient
by coefficient and is divisible by $\Delta=\Delta_0$ in the Laurent
polynomial ring. Also $\Delta_p/\Delta$ has invertible constant
term and symmetric Laurent polynomial coefficients. The same
preservation holds for $D_0^{-1}$ in the formal expansion.

The constant term of $H_1$ is the first Macdonald operator \cite[Ch.~VI]{MacdonaldBook}. On each
homogeneous component it has simple eigenvalues
$\sum_i t^{N-i}Q^{\lambda_i}$ for generic $t,Q$, indexed by
dominant integral weights $\lambda$. Multiplication by a power of
$\prod_i x_i$ reduces the Laurent statement to the ordinary
polynomial basis. Construct a formal eigenvector of $H_1$ from each
Macdonald eigenvector by recursion in total $(p,\omega)$ degree.
At each step the coefficient along the initial vector gives the next
eigenvalue coefficient. On its complement divide by the distinct
constant eigenvalue differences. Only finitely many Laurent monomials
occur in each step. The resulting change of basis and its inverse
therefore act on the completed space, even though no bound on negative
Laurent powers is imposed across degrees in $p$.
In this basis the eigenvalue differences are units also modulo
$\omega^{k+1}$. Every $H_s$ commuting with $H_1$ modulo this ideal
acts diagonally modulo the ideal. Thus all pairs commute through
order $k$ as formal series in $p$.

At a generic position the finitely many shifted unordered
configurations at fixed winding are distinct. Symmetric Laurent
polynomials separate them, so vanishing on this space is
coefficientwise vanishing of the difference operator. Its coefficients
are finite sums of theta quotients in $p$, regular near $p=0$ at
generic parameters. Their zero Taylor series gives meromorphic
vanishing for $0<|p|<1$. This closes the induction in winding and
then in rank. Finally the simultaneous-shift recurrence following
\eqref{eq:qup-dell-current} supplies the other Fourier modes.
\end{proof}

This proves Conjecture~1.1 of \cite{KS} in the formal momentum
expansion of \eqref{eq:qup-dell-current}. The diagonalization in the
proof constructs formal continuations of Macdonald eigenvectors.
The eigenfunction identification for the normalized affine Laumon
series uses the localization weights. Theorem~\ref{thm:dell-all-rank-laumon}
proves this identification at generic framing and coupling in every rank.

%% file: sections/quantum-dell-first-support.tex
\paragraph{The shifts at a first possible obstruction.}
Let $1\leq r,s<N$. Define
\[
 R_{rs}=D_rD_0^{-1}D_s-D_sD_0^{-1}D_r=D_0[H_r,H_s].
\]
Translating a subset of the momentum indices allows the mode numbers
to change. Keeping the central powers of $\omega$ produced by that
translation gives a bound independent of the first unresolved order.

Fix $J\subseteq\{1,\ldots,N\}$, put $v=|J|$, and write
$e_J=\sum_{i\in J}e_i$. Let $\mathcal A$ be the algebra of finite
sums of shifts with meromorphic coefficients on the position cover
at generic $Q,t,p$. Its multiplication is determined by
$T^l f(x)=f(Q^l x)T^l$. For two central formal variables $a,b$ put
\[
 P_j^\pm(a,b;x)=\sum_{|n|=j}a^{d(n)}b^{d(n\mp e_J)}F(n;x)T^n
       \quad\text{in }\mathcal A[[a,b]] .
\]

\begin{lemma}[Subset shifts and the inverse mode]\label{lem:dell-first-hypersimplex}
After reindexing by $e_J$, the mode to be inverted is $P_v^+(b,a;x)$.
It is a unit in the iterated series ring
\[
             \bigl(\mathcal A((a))\bigr)[[b]] .
\]
Thus each coefficient in $b$ is a Laurent series in $a$ bounded below,
and the inverse has no negative powers of $b$.
Suppose all pairs of reduced normalized modes commute modulo $\omega^k$
for some $k\geq1$. For any $T^m$ with nonzero coefficient in
$[\omega^k][H_r,H_s]$ one has $\sum_i m_i=r+s$ and, for every
$J\subseteq\{1,\ldots,N\}$,
\begin{equation}\label{eq:dell-first-subset-bound}
 \sum_{i\in J}m_i\ \geq\ (r+|J|-N)_+ +(s+|J|-N)_+,\qquad
 y_+=\max(0,y).
\end{equation}
Equivalently, $m$ is the sum of the indicator vectors of an $r$-subset
and an $s$-subset. For $r=1$ the only possible sorted shifts are
$(1^{s+1},0^{N-s-1})$ and $(2,1^{s-1},0^{N-s})$.
\end{lemma}

\begin{proof}
The constant term of $P_0^-$ in $a$ is $1$. Since
$d(n+e_J)=d(n)+\sum_{i\in J}n_i$, the first product
$P_r^-(P_0^-)^{-1}P_s^-$ and its reverse have the same extra
$b$-weight on every word of net shift $m$. Thus, if
$c_{h,m}$ is the coefficient of $\omega^h T^m$ in $R_{rs}$,
\[
 P_r^-(P_0^-)^{-1}P_s^- -P_s^-(P_0^-)^{-1}P_r^-
 =\sum_{h,m}a^h b^{h+\sum_{i\in J}m_i}\,c_{h,m}T^m .
\]

Reindexing the sum by $n+e_J$ gives
\[
 P_j^-(a,b;x)=F(-e_J;x)T^{-e_J}
          P_{j+v}^+\bigl(b,a;(t/Q)^{-e_J}x\bigr).
\]
Indeed $T^{-e_J}$ shifts the numerator and denominator in its right
factor by $Q^{-e_J}$, so that the position fractions telescope.
The same left factor pulls out of the difference of the two products.
To compare $b$ orders, first substitute $\omega=ab$, then replace
$T_i$ by $a^{-1}T_i$ for $i\in J$ at each fixed $b$ degree.
Every coefficient at this stage is a finite sum of shifts, so this
substitution takes the original $\omega$ series into
$\mathcal A((a))[[b]]$ and respects multiplication.
Multiplying the twisted $D_j(ab)$ by $a^v$ gives $P_j^+(b,a)$,
since $d(n-e_J)=d(n)-\sum_{i\in J}n_i+v$.
At $b=0$ the pivot $P_v^+(b,a)$ has the explicit leading coefficient
\[
 \sum_{|I|=v} a^{v-|I\cap J|} F(e_I)T^{e_I}.
\]
At $a=0$ only $I=J$ survives. The resulting monomial
$F(e_J;x)T^{e_J}$ has the two-sided inverse
$T^{-e_J}F(e_J;x)^{-1}$. This first inverts the displayed
coefficient in $\mathcal A[[a]]$. Inverting the full mode recursively
in $b$ proves the asserted unit property. The twisted zero mode
itself has constant coefficient $1$ in $b$ before multiplication by
$a^v$. In particular the inverse of the reindexed pivot already lies in
$\mathcal A[[a,b]]$, where it agrees by uniqueness with the inverse
obtained by reindexing the original unit. After extracting monomial
powers of $a$ we work in $\mathcal A((a))[[b]]$, taking a coefficient
in $b$ first and then one in $a$. This uses no interchange of Laurent
expansions.

For $0\leq j<2N$ the central recurrence
$D_{N+i}=\omega^i t^{\binom N2}T_{\rm tot}D_i$ reduces $D_j$ to a
fundamental mode. The extracted $b$ power at $\omega=ab$ is
$(j-N)_+$. In particular the denominator at $j=v$ costs no
$b$ powers, including $v=N$. Reducing $j=r+v,s+v$ extracts
$b^{(r+v-N)_++(s+v-N)_+}$ from both products.
All remaining central factors agree in the two orders. To see
the additional $b^k$, write the three reduced raw modes as their
common twisted zero mode times their left-normalized modes.
The common zero mode factors out of the triple product. By hypothesis
all these normalized modes commute modulo $b^k$ after the twist,
and the normalized pivot is invertible in this quotient as checked
above. Its inverse therefore commutes there as well. The entire
difference is divisible by $b^{k+(r+v-N)_++(s+v-N)_+}$.
Comparing the $a^kT^m$ coefficient proves the bound for $R_{rs}$.
Its order-$k$ coefficient equals that of $[H_r,H_s]$ because all
lower orders vanish and $D_0=1+O(\omega)$.

All words have total shift $r+s$. Applying the subset bound to
singletons and their complements gives $0\le m_i\le 2$. By taking
the complement of the indices where $m_i=2$, their number is at
most $\min(r,s)$, since the sum on any $h$ indices is at most
$\min(r,h)+\min(s,h)$. Assign all the twos to both subsets and
split the ones to complete their sizes. Conversely any such sum
satisfies \eqref{eq:dell-first-subset-bound}.
\end{proof}

%% file: sections/dell-elliptic-laumon.tex
\subsubsection{The stationary elliptic genus in arbitrary rank}
\label{sec:dell-elliptic-laumon}
To identify the geometric eigenfunction we first take the stationary limit
of the affine Laumon elliptic genus. The same argument that controls the
ordinary Euler characteristic gives regularity for both normalizations.

\begin{proposition}\label{prop:dell-stationary-elliptic-genus}
At generic framing and coupling the normalized full-flag elliptic genus
has a coefficientwise stationary limit in every rank, formally in the
cyclic degrees and in $\omega$. Division by the position-constant
series and division by the uninserted elliptic bulk series give the
same line, up to an invertible series in $p$ independent of position.
\end{proposition}
\begin{proof}
Use the elliptic genus of the affine Laumon spaces
\cite[\S8]{LaumonELS}. In the conventions of
Theorem~\ref{thm:ers-laumon-stationary}, put $\beta=Q/t$. Each
denominator monomial $M$ of the ordinary fixed-point formula gives the ratio
$\Theta_\omega(\beta M)/\Theta_\omega(M)$ in the elliptic formula.
Indeed the KS odd theta ratio with tangent weight $1/M$ gives this
ratio times $-\beta^{-1/2}$. The projected tangent dimension is twice
the number of boxes, as in Proposition~\ref{prop:dell-equal-shift-laumon}.
This gives the same factor $\beta^{-1}$ per box as on the eRS boundary.
The bulk has dimension $2Nk$ in degree $k$.

Relative to its value at $\omega=0$ the Euler factor is multiplied by
\[
 \prod_{l\ge1}
 \frac{(1-\omega^l\beta M)(1-\omega^l/(\beta M))}
      {(1-\omega^l M)(1-\omega^l/M)} .
\]
This is a formal unit even at $M=1$. Write $M=M_0 e^{h\epsilon}$
with $\epsilon=\log\kappa$. For fixed $M_0$ its logarithmic
coefficient at order $\epsilon^j$ is a scalar times $h^j$,
coefficientwise in $\omega$. The characterwise moment bounds in the
proof of Theorem~\ref{thm:ers-laumon-stationary} therefore apply to the
additional factors. In that proof the leading constants $c_{a,w}$ now
belong to the coefficient ring completed in $\omega$. The factorials
from the trivial limiting characters are unchanged. The logarithmic
corrections still have degree at most $j+1$ in the row multiplicities,
and their changes on inserting a remainder have degree at most $j$.
The same bounds hold for the change of framing powers of $\kappa$
between the empty remainder and the ordinary bulk sum. Thus the
cancellation of components disjoint from the remainder proves both
assertions over this completed ring. Its normalized constant term
is one in degree zero. This argument gives formal regularity and
does not assert convergence at nonzero elliptic parameters.
\end{proof}

%% file: sections/dell-elliptic-chamber-two.tex
\subsubsection{The two-particle chamber wave and the stationary series}
\label{sec:dell-two-particle-chamber-wave}
For two particles write $y=x_1/x_2=X_2/X_1$ in the reversed flag,
so that the cyclic degrees are $y$ and $p/y$. Remove the leading
character with shift weights $(s_2,s_1/t)$ in the KS order. For use
in the recursion put
\[
 A_j(u)=\sum_{n_1+n_2=j}\omega^{d(n)}s_2^{n_1}s_1^{n_2}u^{n_1-n_2}.
\]
Let $F$ be the stripped wave, normalized by $\operatorname{CT}_y F=1$.
After multiplication on the left by $\Theta_p(y)$, the coefficient
equation for $D_1 F=E D_0 F$ in this frame is
\begin{equation}\label{eq:dell-genus-chamber-recurrence}
 \sum_{k\in\mathbb Z}(-1)^k p^{k(k-1)/2}
 \bigl(A_1-E A_0\bigr)\bigl(Q^m(t/Q)^k\bigr)
 [y^{m-k}]F=0,\qquad m\in\mathbb Z.
\end{equation}
Indeed the theta multiplier contributes $y^k t^{(n_1-n_2)k}$
and the shift on the input contributes $Q^{(n_1-n_2)(m-k)}$.
The scalar $E$ can itself depend on $p$. The other modes follow
from the central simultaneous shift and the Fourier recurrence.

\begin{proposition}\label{prop:dell-unique-chamber}
At a generic spectral ratio there is a unique solution $(F,E)$ of
\eqref{eq:dell-genus-chamber-recurrence} in this normalized formal
chamber, to all orders in both elliptic parameters.
\end{proposition}
\begin{proof}
Order the monomials $y^a(p/y)^b$ by $a+b$. The $k$th theta monomial
adds $\bigl(k(k+1)/2,k(k-1)/2\bigr)$ to $(a,b)$, which strictly raises
the total degree unless $k=0$. At $(0,0)$ the equation gives
$E|_{p=0}=A_1(1)/A_0(1)$. For $m=a-b\ne0$ the multiplier on the
unknown coefficient of $F$ has constant term at $\omega=0$
\[
 (Q^m-1)(s_2-Q^{-m}s_1).
\]
It is a unit at generic framing and $Q$. For $a=b>0$ the coefficient
of $F$ is zero by normalization. The multiplier on the new energy
coefficient is $-A_0(1)$, whose constant term after the minus sign is $-1$. All other terms have already been determined. This proves
existence and uniqueness recursively.
\end{proof}
The recurrence determines the particle wave without reference to a
moduli space. Theorem~\ref{thm:dell-rank-two-laumon} identifies its off-diagonal
coefficients with the stationary limits of the full-flag elliptic genera.

%% file: sections/dell-rank-two-spectral-pencil.tex
\subsubsection{The two-particle spectral pencil}
\label{sec:dell-rank-two-spectral-pencil}
For two particles the spectral parameter lies on an elliptic curve, and
each relative position mode of the cleared current is a section of the
same degree-two line bundle. At integer coupling the eigenfunction equation reduces to finding
a common zero of these sections. At generic coupling we test their
proportionality by two evaluations.

Remove the leading character \(x^\ell\), put \(y=x_1/x_2\), and denote
the normalized relative wave by \(f\), with \(\operatorname{CT}_y f=1\).
The cyclic variables are \(y,p/y\). In the notation of the pencil set
\[
 a=a_1/a_2=tQ^{\ell_2-\ell_1},\quad
 \beta=Q/t,\quad u=1/\beta,\quad Z=zQ^{\ell_1},\quad
 T=\Theta_\omega,\qquad F_Z(x)=T(Zx)T(Za/x).
\]
\begin{lemma}\label{lem:dell-two-particle-spectral-line}
The coefficient of \(y^m\) in the current cleared by \(\Theta_p(y)\)
and stripped of \(x^\ell\) is
\begin{equation}\label{eq:dell-rank-two-root-recurrence}
 J_m(Z)=\sum_{j\in\mathbb Z}(-1)^j p^{j(j-1)/2}
                   F_Z(Q^m u^j)[y^{m-j}]f .
\end{equation}
If these coefficients have a common zero \(Z_*=1+O(p)\), the
spectral section is proportional to \(T(Z/Z_*)T(aZZ_*)\).
Dividing by its constant spectral mode gives the scalar in
\eqref{eq:qup-dell-pencil}.
\end{lemma}
\begin{proof}
The \(j\)th term of the position theta function contributes
\(t^{j(n_1-n_2)}\), and shifting \(y^{m-j}\) contributes
\(Q^{(m-j)(n_1-n_2)}\). The two independent momentum sums in
\eqref{eq:qup-dell-current} give \(F_Z\).
Each \(J_m\) has multiplier \(1/(aZ^2)\) under \(Z\mapsto\omega Z\).
By Riemann-Roch its vanishing at one point cuts out a line in the
two-dimensional space of sections. Evaluation remains of rank one
at the formal lift \(Z_*\) since it has rank one at \(p=0\).
The vacuum section \(J_0(Z)|_{p=0}=F_Z(1)\) has a simple zero at
\(Z=1\) for generic framing, and its constant spectral mode is a
unit at \(\omega=0\).
\end{proof}

%% file: sections/dell-elliptic-period-wave.tex
\paragraph{The theta sections used in the integer-coupling proof.}
\label{par:dell-theta-parity}
For $d\ge1$ let the two spaces of holomorphic theta sections
in the following calculation be specified by
\[
 P(\omega x)=\omega^{-d}c^d x^{-2d}P(x),
 \qquad P(c/x)=\pm P(x).
\]
Denote them here by $V_d^\pm(c)$. Their dimensions are $d+1$ and
$d-1$, respectively. Indeed, divide $P$ by the $d$th power of
$\Theta_\omega(x/\sqrt c)\Theta_\omega(\sqrt c/x)$. The result is
an even or odd elliptic function with a single possible pole, of
order at most $2d$, at the origin after translating by $\sqrt c$.
Even functions are spanned by the powers of $\wp$ through degree
$d$, and odd functions by $\wp'\wp^j$ with $3+2j\le2d$.

%% file: sections/dell-integer-position-wave.tex
\input{sections/dell-integer-fused-geometry}
\input{sections/dell-integer-fused-string}
\input{sections/dell-integer-full-wave}

\paragraph{Interpolation in the coupling.}
\begin{theorem}\label{thm:dell-rank-two-laumon}
For two particles, generic framing and generic \(Q,t\), the stationary
full-flag affine Laumon elliptic genus satisfies the KS spectral pencil
\eqref{eq:qup-dell-pencil} to all orders in the cyclic
degrees and in \(\omega\). After its position-constant normalization it
equals the unique formal DELL chamber eigenfunction. The bulk-normalized
series has the same spectral current.
\end{theorem}
\begin{proof}
Form $J_m$ from the position-constant-normalized
\emph{genus}, without dividing by the one-row coefficient. Write
\begin{equation}\label{eq:dell-integer-coupling-test}
 [p^k]\bigl(J_m(1)J_0(Q)-J_m(Q)J_0(1)\bigr)
 \qquad(k\ge0,\ m+k\ge0).
\end{equation}
Fix the framing ratio \(a\) and the common spectral scale as
\(\beta=Q/t\) varies. For each fixed coefficient of \(\omega\),
\eqref{eq:dell-integer-coupling-test} is a Laurent polynomial in
\(\beta\) over the generic framing and shift field. Indeed a fixed
diagram has denominators independent of \(\beta\), and at a given
\(\omega\)-order its numerator contains only finitely many Laurent
powers of \(\beta\). In cyclic bidegree \((m+k,k)\), division by the
position-constant series with vacuum one uses finitely many products
of diagram weights. Extracting their stationary Laurent coefficient
at \(\kappa=1\) preserves Laurent polynomial dependence. For the cleared current, only finitely many position
shifts contribute to a given cyclic bidegree in
\eqref{eq:dell-rank-two-root-recurrence}, and either spectral theta
factor has finite support in its exponent at fixed \(\omega\)-order.
Theorem~\ref{thm:dell-integer-geometric-wave} makes the determinant
vanish at \(\beta=Q^{r+1}\) for every \(r\ge1\). These values are
distinct at generic \(Q\), so each Laurent polynomial is zero.

Evaluation at \(Z=1,Q\) determines a degree-two section with multiplier
\(1/(aZ^2)\) at generic \(a,Q\). Indeed a nonzero section vanishing
at both points would require \(aQ\in\omega^{\mathbb Z}\) by the
divisor condition. The evaluation map is also invertible at
\(\omega=0\), as is seen using \(F_Z(1)\) and \(F_Z(Q)\).
Moreover \(J_0(Q)\) is a unit since its vacuum value is
\(\Theta_\omega(Q)\Theta_\omega(aQ)\). Vanishing of the determinant
in all degrees places every \(J_m\) on the line spanned by \(J_0\).
Dividing by the constant spectral mode yields the pencil. The
simultaneous shift fixes \(y\) and \(p\), so restoring the leading
character gives the prescribed \(T_{\rm tot}\)-eigenvalue as well.
Proposition~\ref{prop:dell-unique-chamber} gives equality of the
normalized waves. By Proposition~\ref{prop:dell-stationary-elliptic-genus},
bulk normalization multiplies the wave by an invertible series independent
of position, which preserves the eigenfunction equation.
\end{proof}

%% file: sections/dell-integer-fused-geometry.tex
\paragraph{The fixed-point identities at \(t=Q^{-r}\).}
Take \(r\ge1\), \(\beta=Q^{r+1}\), \(R=\kappa^2\), \(V=a/\kappa\), and put
\[
 H(z)=\beta^{-1/2}\frac{\Theta_\omega(\beta z)}{\Theta_\omega(z)},
 \qquad v(z)=H(z)/H(z/Q).
\]
Let \(B_{m,k}(a,\kappa)\) be the coefficient of \(p^ky^m\) in the
raw genus, at framing ratio \(a\) and finite rotation \(\kappa\).
Number rows starting at zero and pad the two partitions by zeros.
Retain rows \(2i+1\) of the first partition and rows \(2i\) of the
second, of lengths \(s_i,t_i\), respectively. Their total length is
\(k\). Write \([l]_Q=(1-Q^l)/(1-Q)\), \(\alpha=Q^{s_0}\), and
\(b=VQ^{t_0}\). The two tautological characters are the retained
character \(S\) and the character \(W\) of the intervening rows.
For framing characters \(u,v\), their diagonal Ext character is
\[
 T(W;u,v)=(1-Q^{-1})(WS^*/R-WW^*+SW^*-SS^*)
                 +vW^*/Q+W/u+uS^*/(RQ)+S/v ,
\]
where star inverts characters \cite[(4.20)]{QEllNegut}. Its dimension
is even. A row drop of size \(d\) contributes the self factors
\(H(Q^{-s})\) for \(1\le s\le d\). Since \(H(Q^{-r-1})=0\),
only drops of size at most \(r\) contribute at generic rotation and
framing.

\begin{proposition}\label{prop:dell-integer-frozen-moments}
For each pair of retained sequences at winding \(k\), its contributions
to the raw coefficients \(B_{m,k}(a,\kappa)\) satisfy
\[
 \sum_m P(Q^m) B_{m,k}(a,\kappa)=0,
 \qquad P\in V_{r+1}^-(VQ^r).
\]
Consequently the position-constant-normalized stationary genus satisfies
the same equations with center \(aQ^r\) at every winding.
\end{proposition}
\begin{proof}
Between retained lengths \(l\ge l'\)
the intervening row can take the consecutive lengths from
\(L=\max(l',l-r)\) to \(L'=\min(l,l'+r)\). Gaps greater than \(2r\)
give no diagrams. The boxes from \(l'\) to \(L\) are forced and
the boxes from \(L\) to \(L'\) can be added in order. The top first
row has \(r\) such boxes of characters
\(\alpha,Q\alpha,\ldots,Q^{r-1}\alpha\). Denote the sums of all forced
and all optional box characters by \(D\) and \(U\), where forced boxes
are counted above the lower retained length. The optional characters
form strings of lengths at most \(r\), with successive ratio \(Q\).
Let \(W_0\) be the minimum intervening character. Writing \(n=\dim U\), the row sums give
\begin{align*}
 S&=\sum_{i\ge0}R^i\bigl([s_i]_Q+V[t_i]_Q\bigr),&
 W_0-S&=D-V[t_0]_Q,\\
 W_0-RS&=[s_0]_Q-U+\alpha[r]_Q-Q^rD,&
 m_0&=\dim D-t_0.
\end{align*}
Indeed \([l]_Q-[L']_Q=Q^r([L]_Q-[l']_Q)\). Also
\(n+2\dim D=r+s_0+t_0\), since the two force counts and the
optional count exhaust each gap. In particular
\(VQ^{r-2m_0}=Q^n b/\alpha\).

If \(X\) is a choice of prefixes of these strings, then \(W=W_0+X\).
The change in the diagonal Ext character is
\[
 \frac{X}{Q^r\alpha}+\frac{b}{Q}X^*
 +(1-Q^{-1})X(U-X)^*
 +(1-Q^{-1})(Q^{-r}XD^*-DX^*).
\]
The last term is invariant under \(z\mapsto\beta^{-1}/z\) and has
dimension zero. Its factors cancel since
\(H(z)H(\beta^{-1}/z)=1\). Writing \(I\) for the chosen labels in
the list of optional characters \(w_1,\ldots,w_n\), its weight relative
to the minimum is therefore
\begin{equation}\label{eq:dell-integer-frozen-subset}
 \prod_{i\in I}g(w_i)
 \prod_{i\in I,\,j\notin I}v(w_i/w_j),\qquad
 g(z)=\frac{H(z/(Q^r\alpha))}{H(z/(Q^rb))}.
\end{equation}
Every nonprefix selection has weight zero by \(v(Q)=0\).
One can keep the \(n-r\) characters outside the top string
independent until the end. In a string its two distinct indices differ
by at most \(r-1\), so none of the denominators of \(v\) vanishes
on specializing these characters. Different row gaps have generic
relative rotation or framing weights.

Put \(c=Q^n b/\alpha\) and let \(P_b\) range over the sections
\[
 P_b(x)=x\Theta_\omega(c/x^2)
    \prod_{h=1}^{r-1}\Theta_\omega(z_hx)\Theta_\omega(z_hc/x).
\]
These span \(V_{r+1}^-(c)\). Indeed an odd section vanishes at the
four fixed points of \(x\mapsto c/x\). Division by
\(x\Theta_\omega(c/x^2)\) gives an even section whose zeros pair
under the involution, giving the displayed factorization. Replacing a
section with center \(VQ^r\) by its value at \(Q^{m_0}x\) produces
precisely the center \(c\).

Sum \eqref{eq:dell-integer-frozen-subset} times \(P_b(Q^{|I|})\) over
all subsets and call this sum \(M(b)\). It is a meromorphic theta
section of degree \(r\) in \(b\). Indeed under \(b\mapsto\omega b\)
the product of the \(g\)'s contributes \(Q^{-(r+1)|I|}\), canceled
by the factor \(x^{r+1}\) in the multiplier of \(P_b(x)\) at
\(x=Q^{|I|}\). Its possible poles are simple at \(b=Qw_l\) modulo
the elliptic period.

We induct on the number of characters outside the top string. At a
pole from such a character \(w_l\), only subsets containing \(l\)
contribute. Remove it, using
\[
 v(w_l/z)=\frac{H(z/(Q^rw_l))}{H(z/(Q^{r+1}w_l))}.
\]
After a common factor is removed the residue is the sum for the shorter
list at \(b'=w_l\), tested by \(P_b(Qx)\). Its center is
\(c/Q^2=Q^{n-1}w_l/\alpha\) there. The induction hypothesis makes
the residue zero.

At a pole \(b=\alpha Q^s\), \(1\le s\le r\), the pole can only
come from selecting \(\alpha Q^{s-1}\). This forces the first \(s\)
top slots. Their interaction with any unchosen remaining character
\(z\) is \(\prod_{i=0}^{s-1}v(\alpha Q^i/z)=g(z)\) at this value of
\(b\), by the same identity. Thus all remaining single-character
factors are common. Only the pair products in
\eqref{eq:dell-integer-frozen-subset} depend on the remaining subset.
For a list of \(N\) characters the sums of these products in sizes
\(j\) and \(N-j\) agree. To see this, take complementary shift sets
in the coefficient of the simultaneous shift in the ordinary elliptic
Ruijsenaars commutator of orders \(j,N-j\), with coupling \(\beta\)
and shift \(Q^r\) \cite{QEllRuij}. Its pair factor is
\(H(z)H(Q^{-r}/z)=v(z)\).
Now \(N=n-s\) and \(P_b(Q^sx)\) is odd with center \(Q^{n-s}\),
so the contributions of complementary sizes cancel. This proves
regularity at the top-string poles, also when the top string is the
entire list.

Finally take \(b=\alpha Q^{-s}\), \(0\le s\le r\). For \(s>0\),
\(g(\alpha Q^{r-s})=0\) forces the last \(s\) top slots to be
absent. Their interaction with every selected character \(z\) is
\(\prod_{i=r-s}^{r-1}v(z/(\alpha Q^i))=1/g(z)\). Thus the remaining
size sums are again equal in complementary sizes, and \(P_b\) is
odd with center \(Q^{n-s}\). This includes \(s=0\), when \(g=1\).
The holomorphic degree-\(r\) section has \(r+1\) distinct zeros at
generic \(Q\), and therefore vanishes. This completes the induction,
including its initial case with no additional characters. Restoring the
minimum weight proves the assertion at finite rotation. Position-constant
division preserves the equations by linearity at each \(k\). Taking
the stationary limit gives the stated center and completes the proof.
\end{proof}

We compare the extreme weights for exchanged retained sequences by
cross multiplication. All cancellations are made with generic characters
after clearing the theta denominators. Only the resulting identity is
specialized, so a zero of an extreme weight never has to be inverted. Keep the common scale in which the
exchanged framings are \(V,1\). Its maximum \(W'\) has the optional
list \(U-\alpha[r]_Q+b[r]_Q\) added to its minimum
\(S+D-[s_0]_Q\). Consequently
\[
 W_0=S+D-\frac{V-b}{1-Q},\qquad
 W'=RS-Q^rD+\frac{V-Q^r b}{1-Q}.
\]
Write \(e=T(W_0;1,V)-T(W';V,1)\) for the difference of the two
diagonal Ext characters. The formula above for \(T\) gives
\[
 e-\beta^{-1}e^*
 =\frac{(Q^r-1)(V-V^{-1})}{Q^r(Q-1)}
 =\sum_{s=1}^r\bigl(VQ^{-s}-\beta^{-1}V^{-1}Q^s\bigr).
\]
In \(e-\sum_{s=1}^rVQ^{-s}\), distinct reciprocal monomials
give product one. A fixed monomial in the character lattice can
only be \(Q^{-(r+1)/2}\), and its value under \(H\) is \(-1\)
by theta inversion. The multiplicity of the fixed monomial is
congruent to \(r\) modulo two since both Ext dimensions are even.
The resulting identity is
\begin{equation}\label{eq:dell-integer-extreme-ratio}
 \frac{\text{weight of the original minimum}}
      {\text{weight of the exchanged maximum}}
 =(-1)^r\prod_{s=1}^r H(VQ^{-s}).
\end{equation}

%% file: sections/dell-integer-fused-string.tex
\paragraph{Complementary subsets at arbitrary integer coupling.}
Write $T=\Theta_\omega$ and put
\[
 H(z)=Q^{-(r+1)/2}\frac{T(Q^{r+1}z)}{T(z)},\qquad
 v(z)=\frac{H(z)}{H(z/Q)},\qquad
 u(z;\alpha,b)=\frac{H(z/(Q^r\alpha))}{H(z/(Q^r b))}.
\]
In particular $v(z)=v(Q^{-r}/z)$. For a list $O$ of independent
characters take
\[
 W=(\alpha,Q\alpha,\ldots,Q^{r-1}\alpha,O),\qquad
 W'=(b,Qb,\ldots,Q^{r-1}b,O),\qquad n=r+|O|.
\]
Define
\[
 A_j(W;\alpha,b)=
 \sum_{\substack{I\subset W\\|I|=j}}
       \prod_{z\in I}u(z;\alpha,b)
       \prod_{z\in I,\,w\notin I}v(z/w),\qquad
 U(W;\alpha,b)=\prod_{z\in W}u(z;\alpha,b).
\]
\begin{lemma}\label{lem:dell-integer-complement}
For \(W,W'\) as above,
\begin{equation}\label{eq:dell-fused-complement}
 A_j(W;\alpha,b)=U(W;\alpha,b) A_{n-j}(W';b,\alpha)
                      \qquad(0\le j\le n).
\end{equation}
In particular the common slots in $O$ may themselves form strings
of length at most $r$ with generic origins. Since $v(Q)=0$, a
nonzero summand selects an initial segment in each string. No two
distinct slots of one such string have ratio $Q^{-r}$.
\end{lemma}

\begin{proof}
First replace $Q^{r+1}$ by a generic coupling $t$ and put
$H_t(z)=t^{-1/2}T(tz)/T(z)$, $v_t(z)=H_t(z)/H_t(z/Q)$.
For an arbitrary list of $N$ slots the sums over $j$-element subsets
with weights
\[
 \prod_{z\in I,w\notin I}v_t(z/w)\qquad\text{and}\qquad
 \prod_{z\in I,w\notin I}v_t(w/z)
\]
are equal. Indeed these sums are the coefficients of the simultaneous
shift of every slot once in the two products of ordinary elliptic
Ruijsenaars operators of orders $j,N-j$, with shift $t/Q$ and
coupling $t$. Only complementary shift sets contribute. Their cross
factor is $H_t(z)H_t(Q/(tz))=v_t(z)$. This uses the usual
commutativity of the ordinary elliptic Ruijsenaars operators \cite{QEllRuij}.

Take a positive integer $h>r+j$ and use the list consisting of $O$
together with $L=r+h$ slots
$\alpha,Q\alpha,\ldots,Q^{L-1}\alpha$. At generic $t$ this is
a regular specialization. In the first sum the selected string
slots must be a prefix, since otherwise one factor is $v_t(Q)=0$.
In the reversed sum they must be a suffix. The factors internal
to the string for a prefix of length $s$ telescope to
\[
 \prod_{i=0}^{s-1}\prod_{l=s}^{L-1}v_t(Q^{i-l})
 =\prod_{i=0}^{s-1}\frac{H_t(Q^{i-s})}{H_t(Q^{i-L})}.
\]
Reversing the order of the string gives exactly the same expression
for a suffix of length $s$ in the reversed sum. Now specialize
$t=Q^{r+1}$. The denominators in the telescoped expression are
regular and nonzero since $s\le j<h=L-r$. If $s>r$ the numerator
contains $H(Q^{-r-1})=0$. This order of specialization avoids
indeterminate individual factors at distance $r$ in the long
string. The factors involving $O$ are regular for generic $O$.

Thus only the first $r$ string slots can be selected on the left
and only the last $r$ on the right. Put $b=Q^h\alpha$. For every
selected slot $z$ the $h$ extra unselected slots contribute
\[
 \prod_{i=r}^{r+h-1}v\bigl(z/(\alpha Q^i)\bigr)
       =u(z;\alpha,b)\quad\text{on the left},\qquad
 \prod_{i=0}^{h-1}v(\alpha Q^i/z)
       =u(z;\alpha,b)\quad\text{on the right}.
\]
These identities also hold when $z$ belongs to the short string,
by telescoping before specialization. We have obtained the equality
between $A_j(W;\alpha,b)$ and the reversed sum on $j$ slots of $W'$
with the same mass $u$. Both sides have multiplier $Q^{-(r+1)j}$
under $b\mapsto\omega b$. Indeed each selected factor $u$ acquires
$Q^{-(r+1)}$, including a slot $z=bQ^i$ on the right, and every
factor $v$ is elliptic. Thus their difference is a meromorphic
section on the momentum elliptic curve. It vanishes at the infinitely
many distinct points $b=Q^h\alpha$ for generic $Q$, and hence
vanishes identically.

Finally $\prod_{z\in W'}u(z;\alpha,b)=U(W;\alpha,b)$. This holds
on the common slots and on the two short strings in reverse order
by $H(v)H(Q^{-r-1}/v)=1$. Taking complements of the $j$ selected
slots of $W'$ gives \eqref{eq:dell-fused-complement}.
\end{proof}

%% file: sections/dell-integer-full-wave.tex
\paragraph{Translation and the representative equations for all \(r\).}
\begin{theorem}\label{thm:dell-integer-geometric-wave}
Let \(r\ge1\), \(t=Q^{-r}\), and take generic \(Q\) and framing ratio
\(a\). Let \(f_m=[y^m]f\) for the stationary two-particle Laumon
series with \(f_0=1\). Then
\[
             f_{m+r}=p^m f_r f_m \qquad(m\in\mathbb Z).
\]
The representative coefficients \(J_0(Z),\ldots,J_r(Z)\) of the
cleared current have a common zero \(Z_*(p)\) with \(Z_*(0)=1\).
Consequently \(f\) is the normalized formal particle wave at this coupling.
\end{theorem}
\begin{proof}
First keep the rotation \(\kappa\) generic. Exchange the retained
row sequences and the two framing characters in the common scale
\((1,V)\), where \(V=a/\kappa\). The two optional lists have the same
lower strings and top strings beginning at \(\alpha\) and \(b\).
Their minimum modes \(m_0=\dim D-t_0\) and
\(\widetilde m_0=\dim D-s_0\) obey \(m_0+\widetilde m_0+n=r\).
Thus \(j\) optional boxes on one side and \(n-j\) on the other
give modes \(m,r-m\). In \eqref{eq:dell-fused-complement} the
factor for selecting all slots in the original list is the reciprocal
of the corresponding factor in the exchanged list. The formula therefore
compares the original weight sum relative to its minimum with the
exchanged weight sum relative to its maximum. Multiplication by
\eqref{eq:dell-integer-extreme-ratio} and summation over retained rows
give the finite-rotation reflection
\begin{equation}\label{eq:dell-all-integer-horizontal}
 B_{m,k}(a,\kappa)
   =\left((-1)^r\prod_{s=1}^r H(VQ^{-s})\right)
                         B_{r-m,k}(\kappa^2/a,\kappa).
\end{equation}
Here exchanging the frames sends \(V\) to \(V^{-1}\), hence \(a\)
to \(\kappa^2/a\). The prefactor is independent of the winding.

Write \(B_m=\sum_k p^kB_{m,k}\) and \(F_m=B_m/B_0\) at finite
rotation. Color exchange gives \(B_{-m}(a,\kappa)=p^m B_m(1/a,\kappa)\)
because it exchanges the two cyclic degrees. Apply
\eqref{eq:dell-all-integer-horizontal} at \(m+r\) and then use the
color exchange. Taking the quotient by the same relation at \(m=0\)
gives
\[
 F_{m+r}(a,\kappa)=p^m F_r(a,\kappa)F_m(a/\kappa^2,\kappa).
\]
At each cyclic degree these normalized coefficients are regular at
\(\kappa=1\) by Proposition~\ref{prop:dell-stationary-elliptic-genus}.
This regularity specializes in \(\beta\) since the raw denominators
are independent of \(\beta\) and division by \(B_0\) is polynomial
in finitely many raw coefficients in each bidegree. Substitution of
\(a/\kappa^2\) preserves regularity at generic \(a\). This proves
the asserted translation, with unit \(\mu=f_r\) by the nonzero
single-row coefficient at \(p=0\).

For the cleared current at this coupling the same translation gives
\[
 J_{m+r+1}(Z)=-\mu p^m J_m(Z),\qquad \mu=f_r.
\]
Indeed, in \eqref{eq:dell-rank-two-root-recurrence} replace \(j\) by
\(j+1\) on the left. The argument \(Q^{m-(r+1)j}\) of \(F_Z\) is
unchanged, and the two multipliers are \(-p^j\) and \(\mu p^{m-j}\).

It remains to show that the representatives share one spectral zero.
Put \(c=aQ^r\), \(c'=aQ^{r+1}\), and \(d_j=j(j-1)/2\).
For an even theta section \(E\in V_r^+(c')\), change indices to
\(n=m-j\) in \eqref{eq:dell-rank-two-root-recurrence}. This gives
\begin{align}
 \sum_{m\in\mathbb Z} E(Q^m) J_m(Z)
 &=\sum_{n\in\mathbb Z} f_n
 \left[\sum_{j\in\mathbb Z}(-1)^j p^{d_j}
           E(Q^j x) F_Z(Q^{-rj}x)\right]_{x=Q^n}=0 .
 \label{eq:dell-integer-adjoint-test}
\end{align}
Indeed each coefficient in the brackets belongs to \(V_{r+1}^-(c)\).
Under \(x\mapsto\omega x\) it has multiplier
\(\omega^{-r-1}c^{r+1}x^{-2(r+1)}\), since
\(a(c')^r=c^{r+1}\). Under \(x\mapsto c/x\), evenness of \(E\)
and \(F_Z(a/x)=F_Z(x)\) exchange \(j\) and \(1-j\), with opposite
signs. The vanishing in \eqref{eq:dell-integer-adjoint-test} now
follows coefficientwise from Proposition~\ref{prop:dell-integer-frozen-moments}.
Indeed \(f_{i+lr}=\mu^lp^{li+rl(l-1)/2}f_i\) for \(0\le i<r\)
and \(l\in\mathbb Z\). This quadratic growth in both directions makes
all rearrangements finite in each power of \(p\).

The equation \(J_0(Z)=0\) has a unique root \(Z_*(p)\) near \(1\),
since \(J_0(Z)|_{p=0}=F_Z(1)\) has a simple zero there. At this
root the translation \(J_{m+r+1}=-\mu p^m J_m\) kills the entire
class \(m=0\bmod r+1\). Group the other terms of
\eqref{eq:dell-integer-adjoint-test} by \(m=i+(r+1)l\), \(1\le i\le r\).
The factor multiplying \(J_i(Z_*)\) in \(J_{i+(r+1)l}(Z_*)\) is
\[
       (-\mu)^l p^{li+(r+1)l(l-1)/2}.
\]
For \(l\ne0\) the exponent is strictly positive. Choose the \(r\) tests
\[
 E_\nu(x)=\prod_{\substack{0\le h\le r\\h\ne\nu}}
       \Theta_\omega(Q^{-h}x)\Theta_\omega(Q^{-h}c'/x),
       \qquad 1\le\nu\le r .
\]
At \(p=0\) the matrix of the resulting system is
\((E_\nu(Q^i))_{\nu,i=1}^r\). It is diagonal with entries already
nonzero at \(\omega=0\) for generic \(Q,a\).
It is therefore invertible over \(\mathbb C(a,Q)[[\omega]][[p]]\).
All \(J_i(Z_*)\) vanish. Translation gives the same zero in every
mode. The degree-two theta sections vanishing there form a line,
so division by its constant spectral coefficient gives the full
pencil by Lemma~\ref{lem:dell-two-particle-spectral-line}.
Proposition~\ref{prop:dell-unique-chamber} identifies its normalized wave.
\end{proof}

For example, at \(r=1\) the translation gives
\(f_m=p^{m(m-1)/2}\mu^m\). The odd test with
\(P(x)=x\Theta_\omega(aQ/x^2)\) then reduces, on setting \(m=1-h\),
to the scalar equation
\begin{equation}\label{eq:dell-one-gap-scalar}
 \sum_{h\in\mathbb Z}p^{h(h-1)/2}(Q\mu)^{-h}
                 \Theta_\omega(aQ^{2h-1})=0,\qquad
 \mu(0)=-\frac{\Theta_\omega(aQ)}{Q\Theta_\omega(a/Q)} .
\end{equation}
The terms \(h=0,1\) give a simple vacuum root. The formal implicit
function theorem determines the multiplier in every winding.

%% file: sections/dell-three-color-reflections.tex
\paragraph{Simple reflections of the full-flag genus.}
Use \(y_i=x_i/x_{i+1}\) for \(i<N\) and \(y_N=p x_N/x_1\) in the
KS order. In the fixed-point formula \(s_i\) denotes the framing of
color \(i\), namely \(a_i\) in the full-flag specialization of \eqref{eq:qup-dell-pencil}
up to a common factor. Thus \(s_i t^{i-1}Q^{\ell_i}\) is independent
of \(i\).
Work at \(t=Q^{-r}\), \(\beta=Q^{r+1}\), with \(r\ge1\). Let
\(B_{\mathbf d}(s,\kappa)\) be the raw elliptic genus in cyclic degree
\(\mathbf d=(d_1,\ldots,d_N)\), with value zero for a negative degree.
Fix all degrees except \(n=d_i\), and put \(D=d_{i-1}+d_{i+1}\),
with cyclic indices. Rotate the colors so that \(i<N\), and write
\(U=u_i^2,\ V=u_{i+1}^2\), so \(V/U=s_i/(\kappa s_{i+1})\).
Write \(s'\) for the parameters with
\((s'_i,s'_{i+1})=(\kappa s_{i+1},s_i/\kappa)\) and the other entries
fixed. Use \(H(z)=\beta^{-1/2}\Theta_\omega(\beta z)/\Theta_\omega(z)\).

\begin{proposition}\label{prop:dell-affine-laumon-reflections}
For \(N\ge3\) the neighboring framing exchange sends \(n\) to
\(r+D-n\). In the resulting degree \(\mathbf d'\) one has
\begin{align}
 B_{\mathbf d}(s,\kappa)&=
 (-1)^r\prod_{l=1}^r H((V/U)Q^{-l})\,
 B_{\mathbf d'}(s',\kappa),                                      \label{eq:dell-N-frozen-reflection}\\
 \sum_{n\ge0}P(Q^n)B_{\mathbf d}(s,\kappa)&=0,\qquad
      P\in V_{r+1}^-\bigl((V/U)Q^{r+D}\bigr).                  \label{eq:dell-N-frozen-moments}
\end{align}
The second statement holds with every row of color other than \(i\)
fixed. At \(r=1\) the test is
\[
  \sum_{n\ge0} Q^n\Theta_\omega\bigl((V/U)Q^{1+D-2n}\bigr)
                         B_{\mathbf d}(s,\kappa)=0 .
\]
\end{proposition}
\begin{proof}
Use the characters \(V_j=\kappa^{-j}B_j/(1-Q)\) and framings
\(u_j^2=\kappa^{-j}/s_j\) from the diagonal Ext calculation in the
proof of Theorem~\ref{thm:ers-laumon-stationary}
(p.~\pageref{page:laumon-periodic-characters}). The adjacent-color
calculation on p.~\pageref{page:laumon-adjacent-color-characters}
leading to \eqref{eq:ers-higher-stable-exchange} uses
\(V_{j+N}=\kappa^{-N}V_j\) across the cyclic cut. Abbreviate
\(A=V_{i-1},\ W=V_i,\ B=V_{i+1}\), with periodic lifts at the cut.
Freeze all rows except those of color \(i\). In each partition,
two adjacent retained rows whose drop exceeds \(r\) give a zero
contribution throughout the slice. Such a pair stays adjacent under
the tail exchange below. Discard these zero contributions. In the
remaining partitions,
the unfrozen rows other than the top row of framing \(i\) lie
between retained lengths \(l\ge l'\). Row drops are at most \(r\);
the range for the intervening length is therefore
\([L,L']=[\max(l',l-r),\min(l,l'+r)]\). Both sides have empty
contribution when a retained gap exceeds \(2r\). Call the character
of boxes between \(l'\) and \(L\) in these rows \(C\).
The boxes between \(L\) and \(L'\) give optional strings.
Let \(s_0\) denote the length below the top row of framing \(i\),
and \(t_0\) the top length of framing \(i+1\). There is an additional
top string \(\alpha,\ldots,\alpha Q^{r-1}\), \(\alpha=UQ^{s_0}\).
Write \(b=VQ^{t_0}\), let \(S\) be the sum of all optional characters,
and put \(h=\dim S\).

For the minimum \(W_0\) the row-by-row differences are
\begin{align*}
 W_0-B&=C-V[t_0]_Q,&
 W_0-A&=U[s_0]_Q-S+\alpha[r]_Q-Q^r C,\\
 n_0&=d_{i+1}+\dim C-t_0,&
 h+2\dim C&=r+d_{i-1}-d_{i+1}+s_0+t_0 .
\end{align*}
Indeed \(B\) lists the following rows, together with the unpaired top
row of framing \(i+1\). The predecessor rows in \(A\) have the same
characters per column as their successors in \(W\) in the periodic lift.
In each intervening gap
\([l]_Q-[L']_Q=Q^r([L]_Q-[l']_Q)\), where
\([v]_Q=(1-Q^v)/(1-Q)\). These facts give the two character
differences and their dimensions. In particular
\((V/U)Q^{r+D-2n_0}=Q^h b/\alpha\).

Retain in the diagonal Ext character all terms involving \(W,U,V\).
With \(J=1-Q^{-1}\), their sum is
\[
 J(WA^*+BW^*-WW^*)+W/U+VW^*/Q+UA^*/Q+B/V .
\]
For one box of color \(i\), \(A=B=0\) and \(W=U\), so its two
denominator weights are \(Q^{-1}\) and \(V/(QU)=s_i/(\kappa Qs_{i+1})\).
At \(r=1\) we have \(\beta=Q^2\), and theta inversion gives
\(H(Q^{-1})=-1\). Relative to the empty diagram \(B_{\mathbf 0}=1\),
the one-box coefficient is therefore
\[
 B_{e_i}(s,\kappa)
   = H(Q^{-1})H(V/(QU))
   =-\frac{\Theta_\omega(QV/U)}{Q\,\Theta_\omega(V/(QU))}.
\]
This is \eqref{eq:dell-N-frozen-reflection} at \(n=1,D=0\), and the
two terms of \eqref{eq:dell-N-frozen-moments} cancel at these framings.

For a selection \(X\) from the optional strings, insertion of \(W_0+X\)
and use of the two character differences change this sum by
\[
 X/(Q^r\alpha)+(b/Q)X^*+JX(S-X)^*
                  +J(Q^{-r}XC^*-CX^*) .
\]
The last term cancels in reciprocal pairs under \(H\). Thus the
relative subset weights are precisely
\eqref{eq:dell-integer-frozen-subset}. Different slots outside the
top string either have distinct framing or rotation characters, or
belong to one string of length at most \(r\). The specialization is
therefore regular as in Proposition~\ref{prop:dell-integer-frozen-moments}.
The theta identity proved there gives \eqref{eq:dell-N-frozen-moments}
with its stated center after shifting \(n=n_0+|X|\).

Exchange the tail strictly below the top row of framing \(i\) with the
whole partition of framing \(i+1\), exchanging \(U,V\) at the same time.
More precisely, exchange their retained rows and then sum again over
the intervening rows. The initial colors of the two tails agree and
their rotation powers agree in the periodic lift. Thus every frozen
tautological character, \(C\), and the lower optional strings are
unchanged. The new top string starts at \(b\); \(s_0,t_0\) interchange.
The exchanged minimum degree \(\widetilde n_0\) satisfies
\(n_0+\widetilde n_0+h=D+r\). Complementation of selected slots
in \eqref{eq:dell-fused-complement} compares the original sum relative
to its minimum with the exchanged sum relative to its maximum.

Here too we clear denominators before comparing extreme terms. To
check possible coincidences, compare first the framing index, then
the power of the rotation, then the column power of $Q$. Distinct
framings separate different diagrams. Within one diagram different
lifts of a color differ by powers of $\kappa^{-N}$, including the
comparison across the cut from $N$ to $1$. At a common lift the
remaining comparisons are within a single consecutive string, including
its endpoints. We perform the cancellations before the stationary
specialization can identify different lifts.

For clarity the two extreme characters, in the common framing scale, are
\[
 W_0=B+C-\frac{V-b}{1-Q},\qquad
 W'=A-Q^rC+\frac{V-Q^r b}{1-Q}.
\]
The second follows by adding \(S-\alpha[r]_Q+b[r]_Q\) to the
exchanged minimum \(B+C-U[s_0]_Q\). In the preceding Ext expression
let \(e\) be its value at \(W_0;U,V\) minus its value at \(W';V,U\).
Substitution gives
\[
 e-\beta^{-1}e^*
 =\frac{(Q^r-1)(V/U-U/V)}{Q^r(Q-1)}
 =\sum_{l=1}^r\left((V/U)Q^{-l}-\beta^{-1}(U/V)Q^l\right).
\]
Thus all other factors cancel in reciprocal pairs, with the sign
\((-1)^r\) from the parity of the dimension as in
\eqref{eq:dell-integer-extreme-ratio}. All contributions independent
of \(W,U,V\) were the same before and after the exchange, so this
is the full ratio. It is independent of the retained rows. Summing
over them proves \eqref{eq:dell-N-frozen-reflection}.

For \eqref{eq:dell-N-frozen-moments}, division by the position-constant
series is a convolution with powers \(p^l\). In each summand replacing
\(n\) by \(n-l\) changes \(D\) to \(D-2l\), and the test
\(P(Q^lx)\) is odd with center \((V/U)Q^{r+D-2l}\). Thus the
same moment holds after normalization. The explicit spanning products
for these odd tests in Proposition~\ref{prop:dell-integer-frozen-moments}
vary regularly with the center. Taking \(\kappa\to1\) gives all
stationary moments with center \((s_i/s_{i+1})Q^{r+D}\).
\end{proof}

\paragraph{The normalized framing reflection.}
After setting \(p=\prod_i y_i\), write \(m_j=d_j-d_N\)
for \(1\le j<N\), and let \(f_m\) be the stationary Laumon
coefficient with the position-constant series divided out. In these
coordinates a finite simple reflection preserves \(d_N\) and changes
\(m_i\) to \(r+m_{i-1}+m_{i+1}-m_i\), where \(m_0=m_N=0\).
Denote the resulting vector by \(m'\) and the transposition of the
two stationary framings by \(\sigma_i\). The normalized reflection is
\begin{equation}\label{eq:dell-N-normalized-framing-reflection}
 f_m(s)=\frac{f_{m'}(\sigma_i s)}{f_{r e_i}(\sigma_i s)} .
\end{equation}
Indeed the raw reflection of mode zero gives \(r e_i\) on the
exchanged side. Dividing by this identity at finite rotation expresses
the quotient solely in normalized coefficients at \(s'\); the vacuum
of the denominator is a nonzero one-row weight. This gives the
stationary formula without taking a limit of a ratio of two raw
series separately.

%% file: sections/dell-three-color-current.tex
\paragraph{The cleared current on a simple-root slice.}
Use the ordered particle coordinates of \eqref{eq:qup-dell-current}.
Write \(b_i=t^{i-1}Q^{\ell_i}\), so that \(b_{i+1}/b_i=s_i/s_{i+1}\)
in the geometric framing. For a relative monomial \(x^\lambda\) one
has \(\lambda\in\mathbb Z^N\), \(\sum_i\lambda_i=0\).
In cyclic degree \(d\) its coefficient occurs at winding \(d_N\)
and \(\lambda_i=d_i-d_{i-1}\) with \(d_0=d_N\).
Remove the leading character and write \(f_\lambda=[x^\lambda]f\).
Let \(C_\delta=[x^\delta]\prod_{a<b}\Theta_p(x_a/x_b)\).
At \(t=Q^{-r}\) the relative coefficient of the current after clearing
the position denominators is
\begin{equation}\label{eq:dell-many-cleared-slice-current}
 J_\lambda(z;b)=
 \sum_{\delta} C_\delta f_{\lambda-\delta}
 \prod_{h=1}^N\Theta_\omega\bigl(zb_h Q^{\lambda_h-(r+1)\delta_h}\bigr).
\end{equation}
Indeed the position numerator has coefficient
\(C_\delta t^{\sum_h n_h\delta_h}\), and the shift \(T^n\) contributes
\(Q^{\sum_h n_h(\lambda_h-\delta_h)}\) on the input monomial.
Summing the independent momentum indices gives the displayed product.

For \(i<N\) let \(\alpha_i=e_i-e_{i+1}\) and let \(\sigma_i\)
exchange positions \(i,i+1\). The denominator satisfies
\[
 C_{\sigma_i\delta+\alpha_i}=-C_\delta .
\]
This follows from \(\Theta_p(1/v)=-v^{-1}\Theta_p(v)\). In particular,
if the geometric framing reflection is written
\(f_\gamma(b)=A_i(b;p) f_{\sigma_i\gamma+r\alpha_i}(\sigma_i b)\),
then
\begin{equation}\label{eq:dell-many-cleared-slice-exchange}
 J_\lambda(z;b)=-A_i(b;p)
        J_{\sigma_i\lambda+(r+1)\alpha_i}(z;\sigma_i b).
\end{equation}
In the reflected summand the momentum exponent is
\(\sigma_i(\lambda-(r+1)\delta)\). Both the scalar and the sign
are independent of \(z\).

\begin{lemma}\label{lem:dell-many-cleared-slice-moments}
Assume the geometric simple-root moment equations at \(t=Q^{-r}\).
Fix the components of \(\lambda\) outside \(i,i+1\), and let
\(M=\lambda_i+\lambda_{i+1}\). For every spectral parameter \(z\),
\[
 \sum_{\lambda\ {\rm on\ this\ slice}} E(Q^{\lambda_i})J_\lambda(z;b)=0,
 \qquad E\in V_r^+\!\left((b_{i+1}/b_i)Q^{M+r+1}\right).
\]
There are \(r+1\) independent test sections. In cyclic degrees, at
fixed \(d_j\) for \(j\ne i\), the variable of evaluation is \(Q^{d_i}\)
and its center is \((b_{i+1}/b_i)Q^{d_{i-1}+d_{i+1}+r+1}\).
These conclusions also hold at the affine simple root after cyclic rotation.
\end{lemma}
\begin{proof}
Set \(\gamma=\lambda-\delta\) in
\eqref{eq:dell-many-cleared-slice-current}. Fix the components of
\(\gamma\) outside \(i,i+1\) and put \(m=\gamma_i+\gamma_{i+1}\).
The corresponding components of \(\delta\) are fixed as well.
In the variable \(x=Q^{\gamma_i}\) the test of the input coefficients
\(f_\gamma\), up to the spectator theta factors, is
\[
 \sum_{\delta} C_\delta\,
 E(Q^{\delta_i}x)
 \Theta_\omega(zb_i Q^{-r\delta_i}x)
 \Theta_\omega(zb_{i+1} Q^{m-r\delta_{i+1}}/x).
\]
Write \(c=(b_{i+1}/b_i)Q^{m+r}\) and \(c'=(b_{i+1}/b_i)Q^{M+r+1}\).
Under \(x\mapsto\omega x\) every summand acquires the same factor
\(\omega^{-(r+1)}c^{r+1}x^{-2(r+1)}\), since
\(\delta_i+\delta_{i+1}=M-m\).
Under \(x\mapsto c/x\) pair \(\delta\) with
\(\sigma_i\delta+\alpha_i\). The two momentum factors exchange places.
The two arguments of \(E\) have product \(c'\), and the coefficients
\(C_\delta\) have opposite signs. The test therefore belongs to
\(V_{r+1}^-(c)\) coefficientwise in \(p\). The geometric moment
equations annihilate it. At fixed winding the position denominator has
finite Fourier support. The geometric coefficients on each input slice
also have finite support at fixed cyclic transverse degrees by the row
drop bound. This justifies the rearrangement.

The space \(V_r^+(c')\) has dimension \(r+1\) by the parity decomposition of the theta sections above.
Since \(\lambda_i=d_i-d_{i-1}\), passage to \(Q^{d_i}\) multiplies the
center by \(Q^{2d_{i-1}}\), giving the cyclic formula.
For the affine root use \(x'=(x_2,\ldots,x_N,x_1/p)\), rotating \(b\)
in the same order. Each reversed position factor is unchanged by
\(\Theta_p(p/v)=\Theta_p(v)\). A relative monomial has coefficient
multiplied by \(p^{\lambda_1}\) in the new cut, both for the wave and
for the cleared current. This is precisely the change of winding from
\(d_N\) to \(d_1\).
\end{proof}

%% file: sections/dell-three-color-pencil.tex
\paragraph{The constant term and the induction on cyclic degrees.}
Let \(J(z)\) be the current applied to the normalized geometric wave,
with the leading character removed and the position denominators
cleared as in \eqref{eq:dell-many-cleared-slice-current}. Write
\(J^{(0)}=[z^0]J(z)\). The following quotient of position-constant
series prescribes the common spectral factor.
\begin{equation}\label{eq:dell-N-balanced-current}
 \mathcal E_s(z)=
 \frac{\operatorname{CT}_x J(z)}
      {\operatorname{CT}_x J^{(0)}},\qquad
 U_s(z)=J(z)-\mathcal E_s(z)J^{(0)} .
\end{equation}
The denominator has constant term one at \(p=\omega=0\), and all
balanced coefficients of \(U_s\) vanish. Multiplication by a scalar
in \(p\) preserves the even test identities of
Lemma~\ref{lem:dell-many-cleared-slice-moments}. Indeed a shift by
\(p^h\) subtracts \(h\) from the input degree in every color,
and \(E(Q^h x)\) has center \(Q^{-2h}\) times the output center.
The proof below uses these identities on \(U_s\).

\dellproofanchor{thm:dell-all-rank-laumon}{proof:dell-all-rank-laumon}
\begin{proof}[Proof of Theorem~\ref{thm:dell-all-rank-laumon}]
For \(N=1\) all degrees are balanced, so the prescribed central character
and position-constant normalization leave only the leading wave.
Theorem~\ref{thm:dell-rank-two-laumon} gives the two-particle statement.
Fix \(N\ge3\) and \(t=Q^{-r}\). At any framing permutation write
\(d=(d_1,\ldots,d_N)\) for the cyclic degrees and define
\[
             S(d)=\sum_j d_j-\max_j d_j .
\]
We prove simultaneously that \(U_s\) vanishes at all degrees of
index \(S\) and that the coefficients of \(\mathcal E_s(z)\) and
\(\mathcal E_{\sigma_i s}(z)\) at \(p^h\) agree when \(S=(N-1)h\).
The induction starts at \(S=0\) with no assumptions. It applies at
every cyclic cut by Lemma~\ref{lem:dell-many-cleared-slice-moments}.

Choose an index \(i\) and fix its transverse degrees with sum \(S\).
Set \(n=d_i\), \(M=\max_{j\ne i}d_j\), \(D=d_{i-1}+d_{i+1}\),
and \(L=r+1\). For \(n<M\) the residual vanishes by smaller index
or by nonnegative cyclic support. We claim it also vanishes for
\(n>L+D-M\). In the reflected degree \(n'=L+D-n\) one then has
\(n'<M\). By \eqref{eq:dell-many-cleared-slice-exchange}, the
coefficient of \(U_s\) is obtained in that degree from
\[
 -A_i(s;p)\bigl(U_{\sigma_i s}
       +(\mathcal E_{\sigma_i s}-\mathcal E_s)J^{(0)}_{\sigma_i s}\bigr),
\]
where \(A_i\) is a unit independent of \(z\). Shifting by the
nonnegative powers of \(p\) in \(A_i\) preserves the strict inequality
between \(n'\) and the transverse maximum. The first term therefore
vanishes by induction. In the second term a possibly unequal scalar
coefficient at \(p^h\) has \((N-1)h\ge S\). Its contribution requires
each transverse degree and \(n'\) to be at least \(h\). Since the
transverse degrees sum to \(S\), they must all equal \(h=M\),
contradicting \(n'<M\). This proves the claim.

On this slice the residual thus has support in \([M,L+D-M]\).
Even sections in \(V_r^+(c')\) give independent evaluations on
any \(l\le r+1\) distinct nodes \(Q^{n_1},\ldots,Q^{n_l}\) at
generic framing, where \(c'=(s_i/s_{i+1})Q^{D+L}\).
Indeed, for column \(j\) use a section containing the \(l-1\) factors
\[
 \prod_{h\ne j}\Theta_\omega(Q^{-n_h}x)
                 \Theta_\omega(Q^{-n_h}c'/x).
\]
Complete it with \(r-l+1\) such pairs at generic arguments. The
evaluation matrix is diagonal with entries that are units already
at \(\omega=0\). If \(D<2M\) this proves that the whole slice
vanishes since its interval contains at most \(r+1\) nodes. Settle
these slices first, for every index and permuted framing at this \(S\).

If \(D=2M\), both neighbors have degree \(M\) and the interval contains
\(r+2\) nodes. At \(n=M\) the residual is already zero if every degree
equals \(M\), by \eqref{eq:dell-N-balanced-current}. Otherwise the
cyclic sequence contains a maximal entry adjacent to a smaller one.
Use that maximal entry as the running index. At least one other
maximal entry remains, and the sum of the new neighboring degrees
is strictly less than \(2M\). This is one of the slices just settled
at the same \(S\). Hence the first coefficient vanishes in either
case. The \(r+1\) even tests give vanishing of the rest. Every degree
of index \(S\) is covered by choosing a maximal entry.

Finally, when \(S=(N-1)h\), take all transverse degrees equal to \(h\).
The residuals at both framings vanish throughout this slice, including
the lower-index coefficients in the scalar convolution. Apply the
exchange formula with reflected degree \(n'=h\). Only the \(p^h\)
coefficient of \(\mathcal E_{\sigma_i s}-\mathcal E_s\) can remain,
multiplied by the vacuum coefficient of \(A_iJ^{(0)}_{\sigma_i s}\),
a unit. Thus this scalar coefficient agrees as well, including \(h=0\).
This completes the induction and verifies all the representative
equations at every indicated integer coupling.

For generic coupling keep the vacuum characters \(b_i\) fixed, or
equivalently fix the framing ratios and the common spectral scale.
Use the unnormalized determinant
\[
     J(z)\operatorname{CT}_x J^{(0)}
           -J^{(0)}\operatorname{CT}_x J(z).
\]
In each cyclic multidegree and at each fixed order in \(\omega\)
this is a Laurent polynomial in \(\beta=Q/t\) over the field of
rational functions of the other parameters, with Laurent polynomial
dependence on \(z\). Indeed each raw diagram contributes finitely
many Laurent powers of \(\beta\) at that order, with denominators
independent of \(\beta\). Dividing by the position-constant series
in a fixed cyclic degree uses finitely many raw coefficients. Taking
the stationary Laurent coefficient preserves this property. In
\eqref{eq:dell-many-cleared-slice-current} the momentum argument at
general coupling is \(zb_j Q^{\lambda_j}\beta^{-\delta_j}\).
Only finitely many momentum terms contribute at the specified order
in \(\omega\), and the position convolution is finite in each cyclic
degree. Thus the asserted Laurent polynomial vanishes at the infinitely
many distinct values \(Q^{r+1}\), and is zero identically.

Removing the common position factor, a unit in the cyclic chamber,
gives \(\mathcal D_{p,\omega}(z)\Psi_s=\mathcal E_s(z)D_0\Psi_s\).
The relative variables are invariant under the simultaneous shift,
so restoring the leading character supplies its specified eigenvalue.
Bulk normalization preserves the pencil by
Proposition~\ref{prop:dell-stationary-elliptic-genus}.

For uniqueness, order the cyclic degrees by their total. The position
denominators are units in this chamber, so the first mode equation
\(D_1\Psi_s=E_1 D_0\Psi_s\) is triangular in this order. At an
unbalanced degree the diagonal coefficient on the new wave coefficient
has value at \(\omega=0\)
\[
       \sum_{j=1}^N b_j\bigl(Q^{d_j-d_{j-1}}-1\bigr).
\]
Here only the constant cyclic term of the position factors can act on
that same degree. The displayed value is nonzero for generic framing
and hence the coefficient is a unit in the formal \(\omega\)-series.
At a balanced degree the wave coefficient is prescribed by
normalization, and the new energy coefficient multiplies a unit with
constant term \(-1\). The vacuum begins the recursion. Thus the first
mode already determines the normalized formal wave uniquely.
\end{proof}

%% file: sections/dell-folded-wilson.tex
\paragraph{An eigenfunction from the elliptic bulk character in every winding.}
The bulk construction has an all-orders consequence for the two-particle
spectrum. We use the regularity of the elliptic $\widehat A_0$
$qq$-character \cite[\S\S4.3, 4.5]{WilsonKPell}. Its fixed-point
expression and stationary specialization are given in
\cite[(52)--(69)]{LaumonGrekov}. Here $\omega$ is the elliptic
parameter in the index, and $p$ counts both ordinary and auxiliary
instantons. We specify the normalization because a change of their
relative fugacities would change the spectral section.

Write $q=Q^{-1}$, $u=t/Q$, $v=1/t$ and use the short theta
$T(b)=(b;\omega)_\infty(\omega/b;\omega)_\infty$. The constant
relating this theta to its Fourier series cancels from the normalized
current. Let $Y(w)$ be the stationary bulk value of the elliptic
universal-sheaf insertion, with vacuum value \(e(w)=T(ws_1)T(ws_2)\). For a partition
$\lambda$ use its corner character
\[
 C_{u,v}(\lambda)=1-(1-u)(1-v)
          \sum_{(i,j)\in\lambda}u^{i-1}v^{j-1}.
\]
For a finite character $C=\sum_b m_b b$ and a function $B$, write
$[C]_B(w)=\prod_b B(bw)^{m_b}$ as in
Theorem~\ref{thm:wilson-folded-two}. In this notation the normalized
stationary bulk character is
\begin{equation}\label{eq:dell-elliptic-qq-section}
 \chi(w)=\frac{\sum_\lambda p^{|\lambda|}[C_{u,v}(\lambda)]_Y(w)}
                 {\sum_\lambda p^{|\lambda|}} .
\end{equation}
The auxiliary arm and leg factors of the elliptic character are all
one at stationarity because their scattering ratios have factors
$T(bq)T(bq_2)/(T(b)T(bqq_2))$ at generic mass and $q_2=1$.
Each added auxiliary box therefore inserts the two numerator shifts
$u,v$ and the two denominator shifts $1,q$. The ordinary tangent
factors are those of Proposition~\ref{prop:dell-stationary-elliptic-genus}.
The auxiliary denominator is independent of the spectral parameter.

\input{sections/dell-elliptic-bulk-regularity}

\begin{proposition}\label{prop:dell-folded-wilson}
For generic two-particle parameters, the relative energy and all the
modes of the normalized KS current are the modes of
$\chi(z)/[z^0]\chi(z)$, coefficientwise in $p$ and $\omega$.
A normalized chamber eigenfunction is obtained from the residues
in \eqref{eq:dell-folded-residue-wave} below.
\end{proposition}
\begin{proof}
We describe the elliptic modification of the bulk column determinant.
First take $|q|,|\omega|<1$ and multiplicatively nonresonant
parameters. Let $T_{i,d}=O(p^d)$ be the rooted series of the stationary
bulk calculation of Theorem~\ref{thm:ers-laumon-stationary}, now with
elliptic Euler factors. Set
\[
 \begin{aligned}
 B_0(w)&=\prod_{i=1}^2\Gamma(ws_i;\omega,q)^{-1},\\
 B(w)&=B_0(w)\prod_{i=1}^2\prod_{c\ge0}
 \frac{T(ws_i q^c\exp(-2\sum_{d>c}T_{i,d}))}{T(ws_i q^c)}.
 \end{aligned}
\]
The elliptic gamma convention is $\Gamma(qb)=T(b)\Gamma(b)$.
Thus $B_0(w)/B_0(qw)=e(w)$. At order $p^k$ only $c<k$ can
contribute to the correction product. At finite rotation the corresponding
factor has $q_2^{h_{i,c}}$ inside the numerator, where $h_{i,c}$ is
the column height. Its ratio to the expression with $w$ replaced
by $qw$ is the elliptic Euler evaluation of the finite virtual
universal-sheaf character. The marked-component calculation of
Proposition~\ref{prop:wilson-stationary-moments} applies with the
elliptic weights by Proposition~\ref{prop:dell-stationary-elliptic-genus}.
It substitutes $\exp(-2\sum_{d>c}T_{i,d})$ for $q_2^{h_{i,c}}$.
Indeed the proof applies termwise to Taylor coefficients at column
variable one, with meromorphic coefficients in $w$. In fixed bulk
degree only finitely many orders survive the stationary pole bound.
It follows that $Y(w)=B(w)/B(qw)$ and that products of finitely
many shifted insertions factor in this limit.

By the residue cancellation above, the finite-rotation coefficients
before the stationary limit have no spectral poles. Each term has
the degree-two multiplier of $e(w)$, since $uv=q$ at stationarity
(and the two numerator shifts have product equal to the denominator
shift already at finite rotation). The finite-rotation product of
the two vacuum framing weights is fixed, or can be held fixed by a
central rescaling. The limit stays in this space of holomorphic sections. Indeed its values
at two generic points have finite limits by the column calculation,
and evaluation there is an isomorphism on this two-dimensional space.
Consequently, for a scalar $c(p)$,
\[
 \chi(w)=c(p)T(ws_2/Z_*)T(ws_1Z_*),\qquad Z_*=1+O(p).
\]
This follows by lifting the simple vacuum zero and using the multiplier
to determine the other zero.

Define $\mathcal X(w)=\sum_\mu p^{|\mu|}
[(u-1)C_{Q,v}(\mu)]_B(w)$. The involution of
\cite[Appendix~A]{GN}, in the form proved in
\eqref{eq:wilson-folded-bilinear}, gives
\[
 \sum_{j\in\mathbb Z}(-1)^j p^{j(j-1)/2}
       \chi(wu^j)\mathcal X(wQ^{-j})=0 .
\]
The paired virtual characters are identical before applying $[\,\cdot\,]_B$.
Thus the identity is unchanged by the replacement of the bulk determinant.

Take the logarithmic residues $x_n$ of $\mathcal X(w)$ at
$w_n=Q^n/s_1$. We spell out why the elliptic images introduce no
additional chamber terms. On the orbit of $s_1^{-1}$ the factor
$1/\Gamma(ws_1;\omega,q)$ has simple zeros for $n\ge0$ and no
poles. Indeed its zeros have $ws_1=q^{-i}\omega^{-l}$, $i,l\ge0$,
and its poles have $ws_1=q^{i+1}\omega^{l+1}$. The poles of
$[p^k](B/B_0)$ and its formal inverse are confined to
$ws_i=q^{-c}\omega^{\mathbb Z}$, $0\le c<k$. Genericity excludes
every new period translate on the orbit under consideration.
For a diagram $\mu$ its corner product is
\[
 \prod_{(i,j)\in A(\mu)}\frac{B(ubw)}{B(bw)}
 \prod_{(i,j)\in R(\mu)}\frac{B(bw/u)}{B(bw)},
 \qquad b=Q^{i-1}v^{j-1}.
\]
For large $n$, only the first-column denominators have zeros on this
orbit. There is one addable box in that column. If a removable box
also occurs there, the numerator of the addable box in column two
has a zero because $uv=Q^{-1}$. Hence there is at most a simple pole
for large $n$. For $n<-k$ there is no pole in degree $p^k$,
since $i-1\le|\mu|\le k$ and the remaining shifted column exponents
on the orbit are also negative. If at an intermediate point a
higher-order pole first occurred in degree $p^k$, its highest
principal coefficients would satisfy
$e(w_n)h_n=e(uw_n)h_{n-1}$ by the bilinear identity and
holomorphy of $\chi$. They vanish for large $n$ and $e(uw_n)\ne0$,
so descending induction rules out all such poles.

In particular $x_n=O(p^{\max(0,-n)})$ and $x_0$ has nonzero
vacuum value. Define the stripped wave by
\begin{equation}\label{eq:dell-folded-residue-wave}
 [y^n]F=u^{-n}x_n/x_0 .
\end{equation}
Inversion of theta gives
$\chi(w)/w=-c(p)s_2 F_{Z_*}(s_1w)/Z_*$.
Taking the residue of the bilinear identity at $w_n$ therefore gives
exactly \eqref{eq:dell-rank-two-root-recurrence} at $Z=Z_*$ for
each $n$. This proves the pencil equation by degree-two evaluation.
Proposition~\ref{prop:dell-unique-chamber} identifies its normalized
particle solution. At fixed $p$-degree the theta identities have
expansions at $\omega=0$, and the chamber recursion has unit diagonal
gaps there. This gives the stated formal result.
\end{proof}
This is a construction from a bulk character and a folded partition
sum. The geometric construction of Theorem~\ref{thm:dell-all-rank-laumon} prescribes a different
geometric expression for the same coefficients, namely the full-flag
orbifold genus. Theorem~\ref{thm:dell-rank-two-laumon} identifies the full-flag genus
with this eigenfunction in the same position-constant normalization.
Thus \eqref{eq:dell-folded-residue-wave} computes its coefficients in
every degree.

\paragraph{The full-flag coefficients and the folded residues.}
The partition involution in the proof of
Theorem~\ref{thm:wilson-folded-two} preserves a virtual character
before any Euler class is applied. Its cancellation therefore still
holds for a multiplicative evaluation in theta functions wherever
the products are defined. Theorem~\ref{thm:dell-rank-two-laumon} and
Proposition~\ref{prop:dell-folded-wilson} identify the same normalized
chamber solution. In the frame $\operatorname{CT}_y f=1$ their equality
gives, for every $m\in\mathbb Z$,
\[
 \lim_{\kappa\to1}[y^m]\frac{f_\kappa}{\operatorname{CT}_y f_\kappa}
 =
 u^{-m}\frac{\operatorname{Res}_{w=Q^m/s_1}\mathcal X(w)\,dw/w}
                {\operatorname{Res}_{w=1/s_1}\mathcal X(w)\,dw/w}.
\]
Here $f_\kappa$ is the elliptic full-flag series, with the leading
character removed. Regularity of a degree-two spectral section
determines its form once its zero is known. It does not identify
these relative-position coefficients.

%% file: sections/dell-elliptic-bulk-regularity.tex
Here one can also verify spectral regularity and the relative
normalization directly in the fixed-point formula. At finite second
rotation write $b=q_2$, $k=qb$, and replace $v$ by $k/u$. In the
ordinary pair of partitions $F$ let $V_F$ denote its box character
with rotations $q,b$, and put
\[
 W=s_1+s_2,\qquad E_F=W-(1-q)(1-b)V_F.
\]
For an auxiliary partition $\lambda$ define
$E_\lambda=1-(1-u)(1-v)V_\lambda$ in the rotations $u,v$.
For either diagram, $E$ is the sum of addable box weights minus $k$
times the sum of removable box weights. Write
$T_F=WV_F^*+k V_FW^*-(1-q)(1-b)V_FV_F^*$ for the reciprocal tangent
character, and similarly $T_\lambda$ in the auxiliary rotations.
Let $h_\gamma(X)=T(\gamma X)/T(X)$. The joint summand in the
unnormalized spectral section is
\[
 p^{|F|+|\lambda|}\,
 \beta^{-2|F|}[T_F]_{h_\beta}(1)\,
 \alpha^{-|\lambda|}[T_\lambda]_{h_\alpha}(1)\,
 [E_F E_\lambda]_T(w),\qquad
 \beta=1/u,\quad \alpha=1/b .
\]
For one auxiliary box the weight is
\[
 b\frac{T(u/b)T(v/b)}{T(u)T(v)} .
\]
At $b=1$ every auxiliary weight becomes one. For the stationary calculation one may take this
limit after dividing the ordinary sum for each fixed auxiliary diagram
by the bulk, as justified below.

For an addable ordinary box $B$ the tangent increment is
$E_F/B+kB E_F^*-(1-q)(1-b)$. Set
\[
 K_{i,j}(X)=\frac{T(X/i)T(X/j)}{T(X/(ij))T(X)} .
\]
From $h_\beta(X)h_\beta(k/X)=\beta K_{u,v}(X)$, the ratio of
weights on adding $B$, omitting $p$, is
\[
 A_F[E_F/B-1]_{K_{u,v}}(1),\qquad
 A_F=\beta^{-1}h_\beta(q)h_\beta(b).
\]
Here the constant addable term has been removed before pairing the
remaining characters. The same calculation for an addable auxiliary
box $c$ gives $A_\lambda[E_\lambda/c-1]_{K_{q,b}}(1)$, with
$A_\lambda=\alpha^{-1}h_\alpha(u)h_\alpha(v)$.

The two diagrams $(F+B,\lambda)$ and $(F,\lambda+c)$ have a possible
common pole at $w_0=(kBc)^{-1}$. Divide both insertions by that for
$(F,\lambda)$. With $s=w/w_0$ the resulting factors are
$[E_\lambda/c]_{K_{q,b}}(s)$ and $[E_F/B]_{K_{u,v}}(s)$,
respectively. On taking the residue at $s=1$ their nonsingular
products are identical after multiplication by the two weight ratios.
Since the logarithmic residue of $K_{i,j}$ is
$-T(i)T(j)/(T(ij)T'(1))$, the remaining cancellation is exactly
\[
 A_F T(q)T(b)+A_\lambda T(u)T(v)
 =uT(q/u)T(b/u)+bT(u/b)T(v/b)=0 .
\]
All poles arise this way from an addable corner paired with a
removable corner. For generic independent $q,b,u$ modulo the
$\omega$-period, equal pole weights require equal row-minus-column
indices for the two ordinary corners and for the two auxiliary
corners. Within a single diagram all addable and removable corner
contents are distinct. Consequently each pole of a summand is simple.
The other framing is disjoint at generic weights. The rank and
determinant of $E_F E_\lambda$ are $2$ and $s_1s_2$, so every
summand has the multiplier of $e(w)$. The same cancellation therefore
holds at every elliptic translate. This proves holomorphy in each
degree with the displayed weights. It also explains why the same
fugacity accompanies the two ways of adding a box.

%% file: sections/rep-1.tex
\subsection{The particle representation and the two elliptic parameters}
\label{rep:1}

In which representation do the modes of \eqref{eq:qup-dell-current}
act? The position parameter $p$ determines a product of elliptic
curves and the lines on which the coefficients live. The momentum
parameter $\omega$ enters the sum over translations. To see the
interaction between the two, we keep track of the line of each
summand before summing over the lattice.

\subsubsection{Translations between flat lines}
Fix $0<|p|<1$ and let $\mathcal V_\chi$ be the space of meromorphic
functions on $(\mathbb C^\times)^N$ with multipliers
\[
 f(p^{e_i}x)=\chi_i f(x),\qquad
 \chi=(\chi_1,\ldots,\chi_N)\in(\mathbb C^\times)^N .
\]
These are sections of an exterior product of flat lines on
$(\mathbb C^\times/p^{\mathbb Z})^N$ in the indicated frame.
Keep the multipliers themselves as labels, even when changing the
frame by a monomial identifies the underlying lines. For $n\in\mathbb Z^N$
write
\[
 A_n=F(n;x)T^n,\qquad
 \rho_i(n)=t^{|n|-Nn_i}.
\]
The theta identity $\Theta_p(pv)=-v^{-1}\Theta_p(v)$ gives
\begin{equation}\label{rep:1-Bloch}
 F(n;p^{e_i}x)=\rho_i(n)F(n;x),\qquad
 A_n\colon\mathcal V_\chi\longrightarrow\mathcal V_{\chi\rho(n)} .
\end{equation}
Indeed each pair containing $i$ contributes $t^{n_j-n_i}$
with $j$ the other index. The product of the multipliers is conserved.
In two particles the two terms of $D_1$ at $\omega=0$ already change
the multipliers by $(t^{-1},t)$ and $(t,t^{-1})$. The first correction
to $D_0$ uses $(t^{-2},t^2)$ and $(t^2,t^{-2})$. Thus a single
generic flat line is too small even for the first of these actions.

Take the direct sum over the orbit of $\chi$ under $\rho(\mathbb Z^N)$
and permutations, counting each multiplier once. Complete this direct
sum in $\omega$. Each coefficient of a mode is a finite sum of maps
\eqref{rep:1-Bloch}, and $D_0=1+O(\omega)$ has an inverse on the
completion. The permutation action carries $A_n$ to $A_{\sigma n}$
under conjugation by $\sigma$, since the alternating signs in the
quotient of Vandermondes cancel. Consequently the invariant subspace
carries the commuting $H_r$ of Theorem~\ref{thm:dell-full-quantum}.
The simultaneous translation $\prod_iT_i$ commutes with each $A_n$
by homogeneity, so one can further prescribe its character.

\subsubsection{Multiplication before taking invariants}
Over the field of meromorphic functions on the product of elliptic
curves the multiplication law is
\begin{align}
 A_n b(x)&=b(Q^n x) A_n,\qquad
 A_n A_m=c(n,m;x)A_{n+m},\nonumber\\
 c(n,m;x)&=\frac{F(n;x)F(m;Q^n x)}{F(n+m;x)} .
 \label{rep:1-product}
\end{align}
The quotient is elliptic in each $x_i$ by \eqref{rep:1-Bloch}.
Cancellation of the middle factors gives the cocycle identity
\[
 c(n,m;x)c(n+m,l;x)=c(m,l;Q^n x)c(n,m+l;x).
\]
This realizes a twisted crossed product on the family of flat lines.
In particular every word with total shift $n$ has the same change
of line, including the words from the expansion of $D_0^{-1}$.

At $t=Q$ the factors $\Delta_p(Q^n x)$ cancel in
\eqref{rep:1-product}, so $c=1$. This is the algebraic reason for the
free translation formula \eqref{eq:dell-equal-shift-conjugation}.
For generic coupling put $u=x_1/x_2$ and
$b(u)=\Theta_p(tu)/\Theta_p(u)$ in rank two. Then
\[
 A_{e_1}A_{e_2}=b(u)b(1/(Qu))T_1T_2,\qquad
 A_{e_2}A_{e_1}=b(1/u)b(u/Q)T_1T_2 .
\]
The second factors have different polar divisors for generic $Q,t$.
Commutativity of the normalized sums thus requires additional
identities beyond the multiplication law of the individual shifts.

\subsubsection{Bloch multipliers and the choice of eigenfunction}
\label{rep:1-orbits}
A formal eigenline in the cyclic chamber does not by itself specify
a state at fixed $p$. Indeed, two natural choices of support in the
multipliers give very different answers to the spectral problem.
Throughout this discussion let $N\ge2$ and take generic $Q,t$ as in
Theorem~\ref{thm:dell-full-quantum}, with $t$ of infinite multiplicative
order. Then $\ker\rho=\mathbb Z(1,\ldots,1)$. The labels on a single
orbit form a torsor for
\[
 \Gamma=\mathbb Z^N/\mathbb Z(1,\ldots,1).
\]

\begin{proposition}\label{rep:1-support}
On the $\omega$-adic completion of the direct sum of Bloch spaces
above, $H_1$ has no nonzero eigenvector with eigenvalue in
$\mathbb C((\omega))$.
\end{proposition}
\begin{proof}
The first nonzero coefficient of a candidate wave has finite support.
A negative order of the eigenvalue is impossible since $H_1$ has
no negative powers of $\omega$. Choose a multiplier orbit meeting
this support and identify it with $\Gamma$. A generic real linear
functional on $\Gamma\otimes_{\mathbb Z}\mathbb R$ separates the
support points on this orbit and also separates the steps $[e_i]$.
The largest step has positive value since the steps sum to zero.
In $H_1^{(0)}=\sum_i A_{e_i}$ the largest step applied to the maximal
support point gives the unique contribution at their sum. It is
nonzero since each weighted translation is invertible meromorphically.
Its label lies beyond the support of the leading input, contradicting
the eigenvalue equation.
\end{proof}

Now fix $m\in\mathbb Z$ and $\prod_i\chi_i=p^m$. For
$\gamma=[n]\in\Gamma$ let $V_\gamma$ be the subspace of
$\mathcal V_{\chi\rho(n)}$ of functions homogeneous of degree $m$
under simultaneous scaling. Then $T_{\rm tot}=Q^m$. Let $\mathbb K$
be the field of meromorphic functions on the product of $N-1$
elliptic curves with coordinates $x_i/x_N$, $i<N$. The space $V_0$
is a line over $\mathbb K$, generated by
\[
 x_N^m\prod_{i<N}
 \frac{\Theta_p(\chi_i^{-1}x_i/x_N)}{\Theta_p(x_i/x_N)} .
\]
Indeed the quotient by this section is homogeneous of degree zero
with trivial multipliers. Each $A_n$ gives a semilinear bijection
$V_\gamma\to V_{\gamma+[n]}$. On the unrestricted product
\[
 \left(\prod_{\gamma\in\Gamma}V_\gamma\right)[[\omega]]
\]
the modes act by finite sums in each component at each order.

For $N=2$, identify $j[e_1]$ with $j\in\mathbb Z$. At order $k$ the
equation $H_1\psi=E_1\psi$ is
\[
 A_{e_1}\psi^{(k)}_{j-1}+A_{e_2}\psi^{(k)}_{j+1}
 - E_1^{(0)}\psi^{(k)}_j
 =\sum_{l=1}^k\big((E_1^{(l)}-H_1^{(l)})\psi^{(k-l)}\big)_j .
\]
Any two adjacent components determine the remaining components in
both directions. The following statement gives the count in every rank.

\begin{theorem}\label{rep:1-initial}
For any $E_1,\ldots,E_{N-1}\in\mathbb C[[\omega]]$ the joint
equations $H_r\psi=E_r\psi$ on the unrestricted product over one
labeled orbit admit $N!$ freely prescribed initial sections. More
precisely, for $\sigma\in S_N$ put
\[
 a^\sigma_{\sigma_j}=\#\{i\mid j\le i<N,\ \sigma_i>\sigma_{i+1}\}.
\]
The map $\psi\mapsto\big((A_{a^\sigma}\psi)_0\big)_{\sigma\in S_N}$
identifies the solution space with
$\prod_{\sigma\in S_N} V_0[[\omega]]$ over $\mathbb C[[\omega]]$.
Here the subscript $0$ denotes the multiplier $\chi$.
\end{theorem}
\begin{proof}
Take the crossed product \eqref{rep:1-product} with coefficients in
$\mathbb K$, impose $A_{(1,\ldots,1)}=t^{\binom N2}Q^m$ and complete
in $\omega$. The imposed translation is central and multiplication
by it sends $A_n$ to $A_{n+(1,\ldots,1)}$. We have one left basis
element $A_n$ per class, represented by $\min_i n_i=0$. A second
topological left basis over $\mathbb K[[\omega]]$ is
\begin{equation}\label{rep:1-basis}
 A_{a^\sigma}H_1^{b_1}\cdots H_{N-1}^{b_{N-1}},
 \qquad \sigma\in S_N,\quad b_r\in\mathbb Z_{\ge0}.
\end{equation}
In both bases each coefficient of $\omega$ has finite support.

We prove triangularity at $\omega=0$ using the exponents of the
Garsia-Stanton descent monomials \cite[\S\S2.6, 3.1--3.4]{RepABR}.
Sort $n_{\sigma_1}\ge\cdots\ge n_{\sigma_N}$, ordering ties by
increasing index. Then $\lambda_j=n_{\sigma_j}-a^\sigma_{\sigma_j}$
is weakly decreasing and $\lambda_N=0$. Set
$b_r=\lambda_r-\lambda_{r+1}$. This gives a bijection with the labels
in \eqref{rep:1-basis}, since a descent forces a strict drop in the
reconstructed $n$.

Each $H_r^{(0)}$ adds a subset of size $r$ to the shift. Taking the
first $r$ letters of $\sigma$ at each step gives $n$. Before removal
of the minimum, the sum of the $l$ largest entries in any output is
at most
\[
 \sum_{j\le l}a^\sigma_{\sigma_j}+\sum_r b_r\min(l,r)
 =\sum_{j\le l}n_{\sigma_j}.
\]
Removing a positive minimum decreases total degree. At equal degree
and equal sorted shape, attaining every bound forces the output
ordering to sort $a^\sigma$ and every chosen subset to be an initial
segment of that ordering. A different ordering permutes indices
within constant blocks of the sorted $a^\sigma$, increasing the
inversion count since $\sigma$ increases within each block. For the
original ordering the path is unique and its coefficient is a product
of nonzero meromorphic factors. This gives triangularity with finite
lower sets by degree, dominance and reverse inversion count.
Successive lifting in $\omega$ proves \eqref{rep:1-basis}.

A family $\psi$ determines the continuous left
$\mathbb K[[\omega]]$-linear functional
$\Phi_\psi(B)=(B\psi)_0$ with values in $V_0[[\omega]]$.
Conversely its values on the $A_n$ recover an arbitrary family
by the bijections $V_{-[n]}\to V_0$. Thus the equations are equivalent
to $\Phi_\psi(BH_r)=E_r\Phi_\psi(B)$ for all $B$. By commutativity
and \eqref{rep:1-basis}, precisely the values on the $A_{a^\sigma}$
are free. Every prescription extends continuously since only finitely
many terms contribute at each order.
\end{proof}

Thus unrestricted multiplier support on a labeled orbit, before
imposing permutation invariance, permits every scalar tuple.
To pick out the chamber wave one must supply further boundary data.
For instance, for a function $f$ homogeneous of degree $m$ and
$\nu=\chi\rho(n)$ one can consider the periodization
\[
 (\mathcal P_\nu f)(x)=
 \sum_{l\in\mathbb Z^{N-1}}\left(\prod_{i<N}\nu_i^{-l_i}\right)
 f(p^{l_1}x_1,\ldots,p^{l_{N-1}}x_{N-1},x_N).
\]
Whenever normal convergence permits reindexing, it gives the
multipliers $\nu$, and \eqref{rep:1-Bloch} gives
$\mathcal P_\nu A_l=A_l\mathcal P_{\nu/\rho(l)}$ for $l\in\mathbb Z^N$.
Theorem~\ref{thm:dell-all-rank-laumon}
leaves open the continuation and summation of the formal series.
A generic leading character also requires a choice of cover.

\subsubsection{The two specializations and the geometric module}
At $\omega=0$ only $n_i=0,1$ survive and the coefficient of a subset
$I$ is
\[
 t^{\binom{|I|}{2}}\prod_{i\in I,\,j\notin I}
 \frac{\Theta_p(tx_i/x_j)}{\Theta_p(x_i/x_j)} .
\]
This gives the elliptic Ruijsenaars action of Section~\ref{rep:3}.
At $p=0$ one specializes the coefficients on the cover. The
Vandermonde becomes polynomial and the sum still runs over all
integer translations. This gives the representation of
Section~\ref{rep:2}, with the polynomial eigenbasis of
Theorem~\ref{thm:dual-all-rank-pieri}. The specialization concerns
the formulas for the operators. The flat lines used in
\eqref{rep:1-Bloch} were defined for $p\ne0$.

The geometric construction starts from the full flag.
Correspondences changing one degree give Yangian actions in
equivariant cohomology and quantum toroidal actions in the equivariant
$K$-theory of affine Laumon spaces \cite{LaumonYangian,LaumonTsy}.
The elliptic genus in
Theorem~\ref{thm:dell-all-rank-laumon} is a generating series of
pushforwards to a point. The theorem identifies a joint eigenline in
the formal chamber representation. Assigning analytic period
characters to that line is a separate problem.

The ordered action must recover the ordering and the inverse
zero mode of the pencil, as well as the changes of line above.
For the spiral construction and the elliptic quantum toroidal
currents see \cite{DELLSpiral,RepKO}. The crossed product
\eqref{rep:1-product} describes individual translations. We next
recover the full current from reflections and then give the formal
DAHA presentation. Analytic specialization of this presentation and
a compatible Hopf structure are left for future work.

%% file: sections/rep-dell-rows.tex
\subsection{Ordered elliptic reflections and the KS modes}\label{drow:rowsec}
The summands of the particle current do not commute individually.
There are two distinct questions about ordering them. Can we resolve the
alternating determinant into rows of difference-reflection operators?
Can we realize the spherical Hamiltonians as symmetric functions
of commuting operators satisfying the second Bernstein relation? We answer the first question here and the
second in Section~\ref{dbr:section}. The row index in the first construction
records a step of a theta flag. It is not an eigenvalue label.

\subsubsection{A reflection with two parameters}
\par\smallskip\noindent\textit{Conventions.}\enspace
All identities are meromorphic for $0<|p|<1$ and generic nonzero parameters. We work on the multiplicative cover unless we specify the line bundles. Put
\[
 \theta(u)=\Theta_p(u)=\sum_{k\in\mathbb Z}(-u)^k p^{k(k-1)/2},\qquad
 K(u,a)=\frac{\theta(au)}{\theta(a)\theta(u)},\qquad
 B_A(u)=\frac{\theta(Au)}{\theta(u)}.
\]
Thus $\theta(pu)=\theta(1/u)=-u^{-1}\theta(u)$. Write $u_{ij}=x_i/x_j$ and let $s_{ij}$ permute positions. The two slots of the elliptic reflection have different roles,
\begin{equation}\label{drow:R}
 R_{ij}(a,A)=B_A(u_{ij})-\theta(A)K(u_{ij},a)s_{ij},\qquad
 R_i(a,A)=R_{i,i+1}(a,A).
\end{equation}
We multiply in the crossed product, so $s_{ij} f(x)= f(s_{ij}x)s_{ij}$ for a multiplication operator $f$. In particular $R_i(a,1)=1$.

\par\smallskip\noindent\textit{The three-particle answer.}\enspace
For all $n,m\in\mathbb Z$ the adjacent operators satisfy
\begin{equation}\label{drow:ans}
 R_1(h,t^n)R_2(h,t^{n+m})R_1(h,t^m)=R_2(h,t^m)R_1(h,t^{n+m})R_2(h,t^n).
\end{equation}
For $(\lambda_1,\lambda_2,\lambda_3)=(3,2,0)$ the successive differences on the left are $1,3,2$. Both words take the labels to $(0,2,3)$. The identity holds before any symmetry condition on the position variables.

\par\smallskip\noindent\textit{Necessity.}\enspace
For generic $p,t,h$ the middle integer is forced. Write $A=t^n$, $B=t^k$, $C=t^m$ and try \eqref{drow:ans} with middle argument $B$. Put $u=x_1/x_2$, $v=x_2/x_3$. The $s_{12}$ coefficient, after cancellation of $-K(u,h)$, requires
\[
 \theta(A)B_B(uv)B_C(1/u)+\theta(C)B_A(u)B_B(v)
 =\theta(B)B_C(v)B_A(uv).
\]
Under $v\mapsto pv$ the left side gains $B^{-1}$ and the right side $(AC)^{-1}$. Thus $B=AC$ when $k\ne0$. For $k=0$ the two terms on the left must cancel. Under $u\mapsto pu$ their multipliers are $C$ and $A^{-1}$, forcing $AC=1$ unless both outer modes vanish, when it already holds. Hence $k=n+m$ in all cases.

\subsubsection{The three-particle braid}
\begin{lemma}\label{drow:ordinary}
For a common second argument $A$,
\begin{equation}\label{drow:YB}
 R_{12}(a,A)R_{13}(ab,A)R_{23}(b,A)
 =R_{23}(b,A)R_{13}(ab,A)R_{12}(a,A).
\end{equation}
\end{lemma}
\begin{proof}
This is the type-$A$ elliptic reflection identity in the conventions of \eqref{drow:R}, cf.\ \cite[\S6]{Ch}. Here is a direct check. Divide each factor by $\theta(A)$, set $u=x_1/x_2$, $v=x_2/x_3$, and write $J(u,b)=K(u,b)K(1/u,b)$. The Fay identity in these variables is
\begin{equation}\label{drow:Fay}
 K(u,a)K(v,ab)=K(v,b)K(uv,a)-K(uv,ab)K(1/u,b).
\end{equation}
Both sides have matching principal parts at $u=1,1/v$ and multiplier $a^{-1}$ under $u\mapsto pu$. Their difference is a holomorphic section of a generically nontrivial degree-zero line and vanishes. Also $J(u,b)-J(u,A)$ is constant in $u$ by ellipticity and cancellation at $1$.

The coefficients of the identity and the two adjacent transpositions in \eqref{drow:YB} agree directly. The two cycles give \eqref{drow:Fay} and its counterpart with interchanged variables. For the transposition $s_{13}$, multiply \eqref{drow:Fay} by $K(u,b)$ and subtract the same formula with $u,v$ interchanged. This gives
\begin{align*}
 K(u,a)K(v,ab)K(u,b)-K(v,a)K(u,ab)K(v,b)\\
 =K(uv,ab)\big(J(v,b)-J(u,b)\big).
\end{align*}
Replacing $b$ by $A$ inside the parentheses cancels the two single-reflection contributions. Meromorphic continuation removes the genericity needed in the divisions.
\end{proof}

\begin{theorem}\label{drow:braid}
Equation \eqref{drow:ans} holds with $t^n,t^m$ replaced by any $A,C$ and $t^{n+m}$ by $AC$. Furthermore
\begin{equation}\label{drow:unit}
 R_i(h,A)R_i(h,A^{-1})=\frac{\theta(hA)\theta(h/A)}{\theta(h)^2}.
\end{equation}
\end{theorem}
\begin{proof}
Interchange the two slots in \eqref{drow:R} to obtain
\[
 R_i(h,A)=-\frac{\theta(A)}{\theta(h)}R_i(A,h)s_{i,i+1}.
\]
Pushing the three transpositions to the right gives \eqref{drow:YB} with $(a,b,A)$ there replaced by $(A,C,h)$, followed by $s_{13}$ and the same scalar on each side. For \eqref{drow:unit} the reflected coefficient cancels by inversion. The direct coefficient is elliptic in $u$, with its possible pole at $1$ removed by the same $J$ identity. Evaluate it at $u=h$. In particular the braid extends through $n=0$, $m=0$ and $n+m=0$.
\end{proof}

In particular, on data with independent integral labels $\lambda_i$,
apply $R_i(h,t^{\lambda_i-\lambda_{i+1}})$ and exchange the labels
at that step. Multiplying the factor by
$\theta(h)/\theta(ht^{\lambda_i-\lambda_{i+1}})$ gives an involution by
\eqref{drow:unit}. Both reduced words see the same three scalar factors.
Thus \eqref{drow:ans} and distant commutativity give the symmetric group
action for any number of labels, on the locus where these factors are
defined.

\subsubsection{Factorization in a flag of theta sections}
Put $X=\prod_j x_j$, $w_n(z)=(-z)^n\omega^{n(n-1)/2}$ and
$\gamma_r(X)=\theta(\kappa Xt^r)/\theta(\kappa X)$.
Choose a basis $\phi_1,\ldots,\phi_N$ of the degree-$N$ theta sections
with multiplier $(-1)^N/(\kappa y^N)$ under $y\mapsto py$.
Alternation gives
$\det(\phi_k(x_j))=c\,\theta(\kappa X)\Delta_p(x)$.
Indeed after division by the alternating product the remaining function
is a section of degree one in each variable with the displayed multiplier,
so the ratio is constant. In two particles, replacing $x_1$ by $t^n x_1$
and $x_2$ by $t^m x_2$ therefore gives the factor
\[
 \gamma_{n+m}(X)t^m
 \frac{\theta(t^{n-m}x_1/x_2)}{\theta(x_1/x_2)}.
\]
In particular even the terms with $n+m=0$ depend on the relative
mode. Removing the common theta factor does not remove the zero
mode of the current.

To resolve the determinant into individual factors, choose generic points $b_1,\ldots,b_{N-1}$. Take the flag of sections successively vanishing at these points. Choose an adapted basis so that $\phi_i,\ldots,\phi_N$ span the sections vanishing at $b_1,\ldots,b_{i-1}$. Set
\[
 h_i(y)=\prod_{a<i}\theta(y/b_a),\qquad
 \kappa_i=\kappa\prod_{a<i}b_a,\qquad X_i=\prod_{j=i}^N x_j.
\]
All suffix minors $D^{[i]}=\det(\phi_k(x_j))_{j,k=i}^N$ factor as
\begin{equation}\label{drow:suffix}
 D^{[i]}=c_i\prod_{j\ge i}h_i(x_j)\,\theta(\kappa_i X_i)
     \prod_{i\le a<b\le N} x_b\theta(x_a/x_b),\qquad D^{[N+1]}=1 .
\end{equation}
Indeed divide out the common zeros in each row and apply the determinant argument above. This choice of flag is sufficient for the construction. It need not describe every flag.

\par\smallskip\noindent\textit{One mode.}\enspace
For $T=t^n$ define
\[
 d_i(T)=\frac{h_i(Tx_i)}{h_i(x_i)}
        \frac{\theta(\kappa_i X_i T)}{\theta(\kappa_i X_i)},\quad
 a_{ik}=(\kappa_i X_iT^{k-i})^{-1},\qquad
 f_i(y)=\frac{h_{i+1}(y)}{h_i(Ty)\theta(\kappa_{i+1} X_i/y)}
 \quad(i<N).
\]
Write $g_i(y)=f_i(y)/y$. In the following product $k$ increases to the right. The order is ordinary operator composition.
\begin{equation}\label{drow:rows}
 C_i[n]=d_i(T)\,g_i(x_i)
  \Big(\prod_{k=i+1}^N R_{ik}(a_{ik},T)\Big)
 g_i(x_i)^{-1}T_i^n,\qquad C_N[n]=d_N(T)T_N^n .
\end{equation}
Each zero mode equals one. At three particles the ordered products inside the conjugations are
\[
 R_{12}(a,T) R_{13}(a/T,T),\qquad R_{23}(a',T),\qquad 1,
 \quad a=(\kappa XT)^{-1},\quad a'=(\kappa_2 X_2T)^{-1}.
\]
Each row uses its own mode. In particular the first row satisfies the exact exchange
\[
 R_{12}(a,T)R_{13}(a/T,T)R_{23}(1/T,T)
 =R_{23}(1/T,T)R_{13}(a/T,T)R_{12}(a,T).
\]
This is \eqref{drow:YB} with a spectator pair. The rightmost factor on the left has symmetric image in $x_2,x_3$. This is the mechanism behind the ordered row construction, as in the elliptic Cherednik restrictions of \cite[Lemmas 6.11--6.12]{Ch}.

\subsubsection{Spherical restriction of the ordered product}
\begin{theorem}\label{thm:dell-theta-rows}
Let $C_i(z)=\sum_n w_n(z)C_i[n]$. For the flag in \eqref{drow:suffix}, in every rank,
\begin{equation}\label{eq:dell-theta-row-current}
 \left.C_1(z)\cdots C_N(z)\right|_{\mathrm{sym}}=
 \left.\sum_r(-z)^r\gamma_r(X)D_r\right|_{\mathrm{sym}}.
\end{equation}
The same identity holds separately for each permutation orbit of the mode tuple, grouping all terms in that orbit on both sides.
\end{theorem}

\begin{proof}
First work with an input symmetric in $x_{i+1},\ldots,x_N$. Every adjacent pair $j,k=j+1$ in this list has the spectator
\[
 R_{jk}(1/T,T)=B_T(u_{jk})+B_T(1/u_{jk})s_{jk}.
\]
Its image is exactly the symmetric subspace for that pair, generically. Divide a symmetric function by $B_T(u_{jk})+B_T(1/u_{jk})$ to produce a preimage. Slide this spectator to the left across the row by \eqref{drow:YB}, using $a_{ik}=a_{ij}/T$. The two row factors reverse order. All other factors commute with the spectator. This proves that the row preserves the indicated symmetry. At $T=1$ use the identity row directly.

Next the restricted row equals
\begin{equation}\label{drow:compact}
 \sum_{j=i}^N \epsilon_{ij}
 \frac{D^{[i]}(T x_j,x_{i+1},\ldots,x_N)}{D^{[i]}(x_i,\ldots,x_N)}
 \frac{s_{ij}(D^{[i+1]})}{D^{[i+1]}}s_{ij}T_i^n ,
\end{equation}
where $\epsilon_{ii}=1$, $\epsilon_{ij}=-1$ for $j>i$, and $s_{ii}=1$. Indeed, choosing $x_i$ uses only direct terms, with coefficient $d_i(T)\prod_{k>i} B_T(u_{ik})$. Choosing $x_j$ for $j=i+1$ requires the first swap followed only by direct terms. Its coefficient is
\[
 -d_i(T)\frac{f_i(x_i)}{f_i(x_j)}
 \frac{\theta(T)\theta(\kappa_i X_i T x_j/x_i)}
      {\theta(u_{ij})\theta(\kappa_i X_i T)}
 \prod_{k>j} B_T(u_{jk}).
\]
Both agree with \eqref{drow:compact} by \eqref{drow:suffix}. Symmetry of the remaining positions now determines every other coefficient, since values at the different selected coordinates are independent for generic positions.

Finally use descending induction on $i$. The summed suffix is symmetric in its own variables, and $T_i^n$ passes its coefficients unchanged. In \eqref{drow:compact} the permuted denominator of the suffix cancels. Relabel its modes. The resulting sum is the cofactor expansion of the shifted $D^{[i]}$ after replacing its first column by the function $D^{[i]}(y,x_{i+1},\ldots,x_N)/D^{[i+1]}$. The replacement adds a linear combination of the remaining columns. Moving row $i$ to the vacated place gives precisely $\epsilon_{ij}$. This proves the determinant ratio. The argument uses only permutations of the modes, proving the orbit assertion as well.
\end{proof}

The factor $\gamma_r(X)$ in \eqref{eq:dell-theta-row-current} multiplies on the left.
Divide each coefficient by its own factor before applying the inverse
zero mode on the left as in \eqref{eq:qup-dell-current}. This gives
precisely the Hamiltonians of Theorem~\ref{thm:dell-full-quantum}.

\subsubsection{Exchange of complete rows}
Write $C_i[n]=A_i[n]T_i^n$ as in \eqref{drow:rows}. Each $A_i[n]$ is
invertible at a generic point by \eqref{drow:unit}, since $a_{ik}$ depends
on the last $N-i+1$ variables through their product. Put
\[
 F(\mathbf n)=A_1[n_1]\cdots A_N[n_N],\qquad
 W(\mathbf n)=C_1[n_1]\cdots C_N[n_N]=F(\mathbf n)T^{\mathbf n}.
\]
The earlier shifts pass through every later coefficient. If $\sigma_i$
exchanges the two mode labels, the unique operator intertwining the
two complete ordered products with a position swap on the right is
\begin{equation}\label{drow:exchange}
 \mathcal J_i(\mathbf n)=F(\sigma_i\mathbf n)s_iF(\mathbf n)^{-1},
 \qquad
 \mathcal J_i(\mathbf n)W(\mathbf n)=W(\sigma_i\mathbf n)s_i .
\end{equation}
Indeed $s_iT^{\mathbf n}=T^{\sigma_i\mathbf n}s_i$. Products of these
intertwiners telescope, so the braid holds with the labels updated
at each step. At $N=3$ the exchange of the last two rows is
\[
 A_1[n]\big(A_2[l]A_3[m]s_2 A_3[l]^{-1}A_2[m]^{-1}\big)A_1[n]^{-1}
 \qquad(\mathbf n=(n,m,l)).
\]
The first row acts on the other two positions through its reflections.
This accounts for the outer conjugation. This exchange is an identity
on the ordered particle module. We use no tensor product structure
on a double-elliptic algebra.

%% file: sections/rep-dell-bernstein.tex
\subsection{The spherical DAHA and the double-elliptic current}
\label{sec:dell-bernstein}
At $p=0$ take the $N+1$ columns indexed by $N,\ldots,0$ and
omit one of them. Divide the resulting determinant on the left by
the determinant of the initial staircase $N-1,\ldots,0$.
The quotient acts by a sum over vertical strips. The change of a power
sum of Cherednik eigenvalues along a strip records precisely the
rows that changed.
We use this observation first at fixed rank and then to write a
single formula for the current in all ranks.

\subsubsection{Position and spectral presentations}\label{dbr:ord}
Let $\mathscr H$ be the ordinary type-$A$ double affine Hecke
algebra over $\mathbf{k}=\mathbb C(Q,t)$, with $Q,t$ generic and
independent. In the position presentation $X_i$ acts by $x_i$ and
$Y_i$ is given by~\eqref{low:Y}. In the spectral presentation
$y_i$ acts by multiplication on
$P=\mathbf{k}[y_1^{\pm1},\ldots,y_N^{\pm1}]$. The rotation $\Pi$
sends $y_1$ to $Q^{-1}y_N$ and $y_j$ to $y_{j-1}$ for $j>1$.
The rightmost operator acts first. Write
\[
 a_i=y_i/y_{i+1},\quad d_i=(1-a_i)^{-1}(1-s_i),\quad
 L_i=t+(a_i-t)d_i,\quad
 X_i=t^{1-i}L_i^{-1}\cdots L_{N-1}^{-1}\Pi L_1\cdots L_{i-1}.
\]
In the latter presentation the $X_i$ are the operators \eqref{low:Y} at $(Q^{-1},t^{-1})$ since
the finite Hecke generators there are $L_i^{-1}$. In particular
$L_i X_i L_i=tX_{i+1}$ and
$\Pi=t^{N-1}X_N L_{N-1}^{-1}\cdots L_1^{-1}$.
Set $\Omega=L_{N-1}^{-1}\cdots L_1^{-1}y_1$. Then
\[
 \Omega X_1=t^{1-N} y_N\Pi=QX_N\Omega,\qquad
 \Omega X_j=X_{j-1}\Omega\quad(j>1).
\]
The first equality follows from $L_i^{-1}y_i L_i^{-1}=t^{-1}y_{i+1}$. For $j=2$, move $y_1$ past the factors with index at least two. Use the braid identity
\[
 (L_{N-1}^{-1}\cdots L_1^{-1})(L_2^{-1}\cdots L_{N-1}^{-1})
 =(L_1^{-1}\cdots L_{N-1}^{-1})(L_{N-2}^{-1}\cdots L_1^{-1})
\]
and $\Pi L_1^{-1}y_1=t^{-1}y_1\Pi L_1$. The other equalities follow from $\Omega L_j=L_{j-1}\Omega$ for $j>1$. Substitution gives
$t^{i-1}L_i\cdots L_{N-1}\Omega L_1^{-1}\cdots L_{i-1}^{-1}=y_i$.
These formulas implement the change of presentation, including the normalization of $X_i$.

We take $e_t$ to be the finite Hecke projector, replacing
$\mathsf T_i$ by $L_i$ on the spectral side. The inverse-parameter
projector is the same $e_t$, since $L_i^{-1}$ has character $t^{-1}$
on precisely the trivial finite summand. Thus the spherical restriction
uses~\eqref{low:macrest} with inverted parameters.
\subsubsection{The current and its elementary coefficients}\label{dbr:current}
For any space of words $V$ use $V[[p,\omega]]$ with finite support in a basis of $V$ at each bidegree. Write
\[
 \Theta_\omega(u)=\sum_{n\in\mathbb Z}(-u)^n\omega^{n(n-1)/2},\qquad
 \Delta_p(x)=\prod_{i<j}x_j\Theta_p(x_i/x_j).
\]
Use $T_i f(x)=f(x_1,\ldots,Qx_i,\ldots,x_N)$. The KS current \cite{KS} in the normalization of \eqref{eq:qup-dell-current} is
\[
 \mathcal D_{p,\omega}(v)=\sum_{n\in\mathbb Z^N}(-v)^{\sum_i n_i}
 \omega^{\sum_i n_i(n_i-1)/2}
 \frac{\Delta_p(t^n x)}{\Delta_p(x)}T^n,\qquad
 \mathcal H_{p,\omega}(v)=([v^0]\mathcal D_{p,\omega}(v))^{-1}\mathcal D_{p,\omega}(v).
\]

Brackets $[v^j]$ extract a Laurent coefficient. For an operator
algebra $A$ we work throughout this construction in
\[
 A[[p,v,w]],\qquad w=\omega/v,\qquad \omega=vw .
\]
Indeed $v^j\omega^\ell=v^{j+\ell}w^\ell$, so the allowed indices
are $\ell\ge0$, $j\ge-\ell$. For a shift $n_i$ the two exponents
are $n_i(n_i+1)/2$ and $n_i(n_i-1)/2$, both nonnegative.
Only finitely many shifts contribute to a fixed coefficient.
Extraction of $[v^0]$ keeps the diagonal $v^\ell w^\ell$
and writes it as $\omega^\ell$. This operation is linear and
need not preserve products. We always take the inverse of the
extracted zero mode on the left.

On the symmetric
position module use $J P_\mu^0=J_\mu P_\mu^\omega$ of
\eqref{eq:daha-dual-gauge} and~\eqref{rp:miki:J}, extended by determinant shifts to integral
signatures. Here $P_\mu^0$ are monic Macdonald polynomials and
$P_\mu^\omega$ are the dual elliptic polynomials of
Theorem~\ref{thm:dual-all-rank-pieri}. We shall express
$J^{-1}\mathcal H_{p,\omega}(v)J$ in the ordinary spherical DAHA and denote
its spectral representative by $\mathcal H(v)$. The signed coefficients
commute by Theorem~\ref{thm:dell-full-quantum}. At $p=0$ the
representative is multiplication by
\[
 H(v;y)=\frac{\prod_i\Theta_\omega(v y_i)}{[v^0]\prod_i\Theta_\omega(v y_i)}.
\]

\begin{lemma}\label{dbr:log}
Write $H(v;y)$ in the elementary symmetric functions of the $y_i$
and the inverse determinant. There is a unique substitution
$e_r(y)\mapsto A'_r$ by commuting operators for which this expression
equals $\mathcal H(v)$. It is given by
\begin{equation}\label{dbr:loglaw}
 \sum_{r=0}^N(-u)^r A'_r=
 \exp\left(\sum_{m=1}^N(1-\omega^m)u^m [v^m]\log\mathcal H(v)\right)
 \pmod {u^{N+1}},\qquad A'_0=1 .
\end{equation}
The unit here and below on the symmetric column is the spherical projector.
\end{lemma}
\begin{proof}
The normalized current is one at $v=w=0$ for every $p$.
Its formal logarithm therefore exists in the ring above. The triple product gives
\[
 [v^m]\log H(v;y)=-\frac{\sum_i y_i^m}{m(1-\omega^m)}\qquad(m>0).
\]
For the normalized theta product in $N$ letters the first $N$
signed coefficients are $e_r+O(\omega)$, with higher terms in
$\mathbf{k}[e_1,\ldots,e_N,e_N^{-1}]$. The last coefficient is
$e_N$, a unit. Thus matching those $N$ coefficients determines the
elementary operators successively in $\omega$. All modes agree after substitution. Indeed simultaneous translation of the summation indices gives $H_{r+N}=\omega^r H_N H_r$ for signed modes, where $H_N=t^{\binom N2}T_1\cdots T_N$ in position variables
and $H_N=\prod_i y_i$ on the spectral side. The product obeys
the same rule. For negative $r$ read the identity backwards. Applying the logarithm to the commuting substituted product gives \eqref{dbr:loglaw}. In particular $A'_r=e_r(y)+O(p)$ and $A'_N=\prod_i y_i$.
\end{proof}

\subsubsection{The spherical current at fixed rank}\label{dbr:transfer}
We now compute the current needed in \eqref{dbr:loglaw}. On the symmetric column set $\tau_i^\pm y_i=Q^{\pm1}y_i$ and
\begin{align*}
 R_\omega(u)&=\frac{\Theta_\omega(tu)\Theta_\omega(Qu/t)}{\Theta_\omega(u)\Theta_\omega(Qu)},&
 S_\omega(u)&=\sqrt{R_\omega(u)/R_0(u)}=1+O(\omega),\\
 c_I(y)&=t^{-\binom{|I|}2}\prod_{i\in I,\ j\notin I}
 \frac{y_i/t-y_j}{y_i-y_j} S_\omega\left(\frac{y_i}{Q y_j}\right),&
 B_r(v)&=\sum_{|I|=r} c_I(y)
 \prod_{i\in I}\frac{\Theta_\omega(tv y_i/Q)}{\Theta_\omega(v y_i)}\,\tau_I^- .
\end{align*}
We take the unique formal square root with constant coefficient $1$.
Cancel the rational factors of $R_0$ in $R_\omega/R_0$ before
specializing its argument, including in the strip formula
\eqref{dbr:strip}. Here $\tau_I^-=\prod_{i\in I}\tau_i^-$. The identification with the omitted columns is proved below. Use the companion matrix $M_s$ with first column
$(({-1})^{r-1}B_r(vt^s))_{r=1}^N$ and remaining columns $\mathbf e_1,\ldots,\mathbf e_{N-1}$, the first $N-1$ coordinate vectors. Put
\[
 u_k=
 \begin{cases}
 M_0\cdots M_{k-1}\mathbf e_N,& k>0,\\
 \mathbf e_N,& k=0,\\
 M_{-1}^{-1}\cdots M_k^{-1}\mathbf e_N,& k<0 .
 \end{cases}
\]
In the position representation take $B_r$ to be the ratios of
column minors specified below, with the inverse on the left. The proof identifies
their restrictions to symmetric functions with the displayed
spectral operators after passage to the position presentation and
conjugation by $J$. We use $M_s$ and $U_p$ in the same realization
as their factors $B_r$. The right coordinates above then follow from
\[
 (c_k)_i=x_i^k\Theta_\omega(vt^k T_i),\qquad
 (c_{N-1+s},\ldots,c_s)M_s=(c_{N+s},\ldots,c_{1+s}).
\]
The term of $B_N$ at $v=w=0$ is invertible, so we can invert
$B_N$ in the same formal ring.

For descending $k$ let $f_k(p)=[x^k](-1)^{\binom N2}\Delta_p(x)$. Define
\begin{align}
 U_p(v)&=\sum_{k_1>\cdots>k_N} f_k(p)
 \sum_{\rho\in S_N}\operatorname{sgn}(\rho)
 (u_{k_N})_{\rho(N)}\cdots (u_{k_1})_{\rho(1)}, \label{dbr:comp}\\
 \mathcal H(v)&=\left([v^0](H(v;y)U_p(v))\right)^{-1}H(v;y)U_p(v).
 \label{dbr:pivot}
\end{align}
To verify the reversed order in \eqref{dbr:comp}, move the entry from column 1 to the right in each determinant monomial. Entries in different rows commute. Substitute its expansion with coefficients on the right. In the remaining determinant do the same with column 2, and continue. The right coefficients accumulate in reverse order. Only permutations of the staircase survive. This gives the alternating sum before left normalization. For example the columns $2,-1$ at $N=2$ give $B_1(v/t)B_2(v/t)^{-1}B_1(v)-B_2(v/t)^{-1}B_2(v)$. The zero mode inverted in~\eqref{dbr:pivot} is $1+O(p)$.

\begin{theorem}\label{thm:dell-spherical-current}
For every particle number the coefficients of the left-normalized
KS current on symmetric Laurent polynomials lie in
$J(e_t\mathscr H e_t)[[p,\omega]]J^{-1}$, with $\mathscr H$ the
ordinary DAHA acting in the position representation. Their spectral
representatives after undoing $J$ are precisely \eqref{dbr:pivot}.
\end{theorem}
\begin{proof}
Let $A(v)=\det(c_{N-1},\ldots,c_0)$ in the position representation.
Here $B_r(v)$ is $A(v)^{-1}$ times the determinant obtained by
omitting $c_{N-r}$ from $c_N,\ldots,c_0$ in that order.
Entries in distinct rows commute. The transpose cofactor matrix
multiplied on the right by the column matrix gives $A(v)I$.
The constant matrix in $v,w$ is Vandermonde. Its determinant
is invertible off the position diagonals, so the inverse matrix
lifts in the $(v,w)$-adic topology. The $r$th right coordinate of $c_N$ is
$(-1)^{r-1}B_r(v)$. Multiplying row $i$ by $x_i^s$ and replacing $v$ by $vt^s$
gives the transfer in \eqref{dbr:comp} for every integer $s$.

Write $z$ for the auxiliary variable in the strip calculation.
On $P_\mu^0$ set $V_i=t^{N-i}Q^{\mu_i}$. The omitted-column identity in Theorem~\ref{thm:dual-all-rank-pieri} gives the coefficient at the dominant strip $\mu\mapsto\mu+e_I$, $|I|=r$, for $B_r$ in the elliptic basis as
\[
 \prod_{i\in I}\frac{\Theta_\omega(tzV_i)}{\Theta_\omega(QzV_i)}
 \prod_{\substack{j<i\\j\notin I,\,i\in I}} R_\omega(V_i/V_j).
\]
Here $e_I=\sum_{i\in I}\epsilon_i$. Compare this with the Macdonald Pieri coefficient of $e_r(x)$ and multiply by $J_\mu/J_{\mu+e_I}$. The relative factor becomes
\begin{equation}\label{dbr:strip}
 \prod_{i\in I}\frac{\Theta_\omega(tzV_i)}{\Theta_\omega(QzV_i)}
 \prod_{i\in I,j\notin I}
       S_\omega(V_i/V_j) .
\end{equation}
For $j<i$ one original ratio combines with its inverse square root. For $j>i$ the new last factor from \eqref{rp:miki:J} uses $R_\omega(u)=R_\omega(1/(Qu))$. Pairs entirely inside or outside $I$ contribute one to the relative factor. At a forbidden strip the original Pieri coefficient vanishes. We evaluate the relative factor using the branch $S_\omega=1+O(\omega)$ after the rational cancellation above, so this zero is preserved.

Expand the theta products in the two formal variables $z$ and
$\omega/z$. Each coefficient of~\eqref{dbr:strip} is a Laurent
polynomial separately symmetric in the chosen and complementary
letters. For $r=N$ the constant term of $B_N(z)$ in these two
variables acts by multiplication by $\prod_i x_i$ in positions.
It is invertible on Laurent polynomials, so $B_N(z)$ is invertible
in the same formal ring.
For $m\ne0$ let $P_m=\sum_i Y_i^m$ and start with the spherical multiplication $M_{e_r(x)}$. On a strip, right multiplication by $P_m$ inserts $\sum_i V_i^m$, while
\[
 A\ \longmapsto\ \frac{P_m A-A P_m}{Q^m-1}
\]
inserts $\sum_{i\in I}V_i^m$. Their difference inserts the complementary sum. The operations commute since all the $P_m$ commute. Power sums with both signs generate the required separately symmetric Laurent ring. Applying the polynomial \eqref{dbr:strip} in these operations reconstructs the coefficients with no division by a spectral difference. The monic Macdonald polynomials for integral signatures form a basis, so equality on strips determines each coefficient.

On the spectral side the selected powers are evaluated at $y_i/Q$
for the shift $\tau_I^-$. The ordinary restriction of $e_r(X)$ has
the rational prefactor of $c_I$ by \eqref{low:Y} at the inverse
parameters. This proves the displayed $B_r(v)$ formula.

Finally expand the column determinants in the row shifts $T^n$.
The signed alternant sum with coefficients $f_k(p)$ replaces
the trigonometric Vandermonde at $t^n x$ by its elliptic counterpart.
In the position realization just specified, the weighted column sum is
\[
 A(v)U_p(v)=(-1)^{\binom N2}\Delta_p(x)\mathcal D_{p,\omega}(v),
 \qquad A(v)=(-1)^{\binom N2}\Delta_0(x)\mathcal D_{0,\omega}(v).
\]
Dividing on the left by $(-1)^{\binom N2}\Delta_0(x)$ gives
$\mathcal D_{0,\omega}(v)U_p(v)$ on the left and
$(\Delta_p/\Delta_0)\mathcal D_{p,\omega}(v)$ on the right.
The $v$-independent factors $\Delta_p/\Delta_0$ and
$[v^0]\mathcal D_{0,\omega}(v)$ cancel under left normalization.
Passing to spectral variables gives~\eqref{dbr:pivot}.
\end{proof}

\input{sections/rep-dell-spherical}

\subsubsection{An ordered lift for the comparison with elliptic Ruijsenaars}
\label{dbr:section}
The spherical formula is independent of a choice of ordering. For
Section~\ref{sec:daha-ers} we explain how to lift its elementary
operators to a finite Hecke module. Choose a homogeneous section
of the polynomial coinvariants modulo $(e_1,\ldots,e_N)$ stable
under the $L_i$, and a basis $b$ of its image containing $1$.
Such a section exists by semisimplicity. The freeness theorem
for symmetric polynomials, followed by inversion of $e_N$, makes
$b$ a basis of $P$ over $P^{S_N}$. Write $f=b\pi f$.
The coefficient maps admit the dual basis formula
\[
 \pi_\alpha f=\frac{\operatorname{Alt}(b_\alpha^* f)}{\prod_{i<j}(y_i-y_j)}
\]
for the basis dual under the alternating pairing. Indeed the orbit matrix $V_{\sigma\alpha}=b_\alpha(\sigma y)$ has determinant a nonzero constant times the Vandermonde to power $N!/2$, by paired row subtraction and degree count. The alternating pairing thus has constant nonzero determinant. 

One can fix this choice using the exponent filtration. In polynomial degree $d$ let $F_{d,m}$ bound every exponent by $m$, let $I=(e_1,\ldots,e_N)$ in the polynomial ring, and take the sum over $d,m$ of
\[
 F_{d,m}\cap\left(F_{d,m-1}+(I\cap F_{d,m})\right)^{\perp_t},
\qquad
 (f,g)_t=\sum_{w\in S_N}t^{-\ell(w)}(L_w f,L_w g)_0 .
\]
Here $F_{d,-1}=0$ and $(\, ,\, )_0$ pairs equal monomials with coefficient one. Pairing $w$ with $ws_i$ shows $L_i$ is self-adjoint for this form. The subspaces are stable, and the form is nondegenerate on them by positivity for real $t>0$ followed by generic continuation. The successive complements give the desired section.

Write $y_j b=bM_j(e)$, with $e=(e_1(y),\ldots,e_N(y))$.
Substitute the commuting $A'_r$ of~\eqref{dbr:loglaw} for $e_r$
in these matrices. Since $\pi b$ is the identity on symmetric columns,
\begin{equation}\label{dbr:ordered}
 \mathsf W_j=bM_j(A')\pi,\qquad
 [\mathsf W_i,\mathsf W_j]=0,\qquad
 L_i\mathsf W_{i+1}L_i=t\mathsf W_i,\qquad
 \prod_j\mathsf W_j=\prod_j y_j .
\end{equation}
Indeed the matrices of $L_i$ are constant and $A'_N=\prod_j y_j$.
On the symmetric column $e_r(\mathsf W)$ acts by $A'_r$, so the
normalized theta product recovers $\mathcal H(v)$. The individual
operators depend on the section.

For $N\ge2$ write $\mathsf Y_i=\mathsf W_i$ on this module and
$C_i=\Pi\mathsf Y_i\Pi^{-1}$. Set $\delta=C_2-\mathsf Y_1$.
Conjugating~\eqref{dbr:ordered} gives
\begin{equation}\label{dbr:recon}
 C_2=\mathsf Y_1+\delta,\qquad
 C_{i+1}=tL_{i-1}^{-1}C_i L_{i-1}^{-1}\quad(2\le i<N),\qquad
 C_1=Q^{-1}\left(\prod_j\mathsf Y_j\right)(C_2\cdots C_N)^{-1}.
\end{equation}
At $p=0$ the matrices specialize to ordinary multiplication and
$\delta=0$. These identities describe the chosen lift. No mixed
relation for ordered generators is needed to define the spherical
algebra.

%% file: sections/rep-dell-spherical.tex
\subsubsection{One spherical current for all particle numbers}
\label{dbr:hall}
The companion matrices in~\eqref{dbr:comp} have size $N$. A minor
close to the initial staircase can instead be specified by listing
the missing columns. At order $p^k$ this gives determinants of
size at most $k+1$, independently of $N$. A separate bound below
gives the particle number sufficient to distinguish two expressions
for a given coefficient.

Use the trigonometric toroidal presentation of the elliptic Hall
algebra at level $(0,0)$ over $\mathbf k=\mathbb C(Q,t)$, without
degree operators. Set both central elements and their chosen square
roots to one. Put $\mathsf X_m=p_m$ and $P_m=\mathcal S_0(p_m)$
for $m\ne0$. The ordinary particle map is
$\rho_N=\rho_{3,0}^{(N)}$ of Section~\ref{rep:3}. In the convention
of~\eqref{rp:miki:cycle} the four generators have the following images.
\[
\begin{array}{c|cccc}
 &\mathsf X_1&\mathsf X_{-1}&P_1&P_{-1}\\ \hline
 \text{toroidal mode}&p_1&p_{-1}&\ell^-_0&\ell^+_0\\
 \rho_N&\sum_i X_i&\sum_i X_i^{-1}&\sum_i Y_i&\sum_i Y_i^{-1}
\end{array}
\]
The last row acts on symmetric Laurent polynomials. The Cartan
formula preceding~\eqref{rp:edim:eq:forward} gives the first two
entries. At $\omega=0$ the factors $a^\pm_0=1-t^{\pm1}$ in
\eqref{rp:edim:eq:forward} and~\eqref{rp:edim:eq:backward}
cancel in the normalized roots $\ell^\pm$. Their zero modes give
$\rho_N(\ell^-_0)=D_1$ and
$\rho_N(\ell^+_0)=D_{N-1}D_N^{-1}$, respectively, by
\eqref{low:macrest}. Indeed the second operator shifts one variable
backward with coefficient $\prod_{j\ne i}(1-t^{-1}X_i/X_j)/(1-X_i/X_j)$.
Theorem~\ref{rp:miki:inter} at $\omega=0$ then gives, for every
$m\ne0$,
\[
 \rho_N(\mathsf X_m)=\sum_i X_i^m,\qquad
 \rho_N(P_m)=\sum_i Y_i^m,\qquad
 \rho_N(P_m)P_\mu^0=\Big(\sum_i V_i^m\Big)P_\mu^0 .
\]
These images generate the spherical DAHA by the argument of
Proposition~\ref{rep:spherical} at $\omega=0$
\cite[Theorem~3.1]{AtlasSV}. Lemma~\ref{rp:miki:sep} proves joint
faithfulness directly for these normalizations.

We seek a Hall current whose image in the position representation is
\[
 \rho_N(\mathcal H_{\rm Hall}(v))=J^{-1}\mathcal H_{p,\omega}(v)J .
\]
In the spectral representation of Section~\ref{dbr:ord} the same
spherical element acts by $\mathcal H(v)$ on symmetric functions of $y$.
Here $J P_\mu^0=J_\mu P_\mu^\omega$ as in~\eqref{eq:daha-dual-gauge}.
Both the change of polynomial basis and the diagonal factors $J_\mu$
enter the strip coefficients in~\eqref{dbr:strip}.

Define
\begin{align*}
 \mathcal T(v)&=\exp\left(-\sum_{m>0}
 \frac{v^mP_m+\omega^m v^{-m}P_{-m}}{m(1-\omega^m)}\right),&
 F(v)&=\frac{\mathcal T(tv)}{\mathcal T(Qv)},&
 f(u)&=\frac{\Theta_\omega(tu)}{\Theta_\omega(Qu)} .
\end{align*}
In the spectral presentation $\mathcal T(v)$ acts by
$(\omega;\omega)_\infty^{-N}\prod_i\Theta_\omega(vy_i)$.
Consequently $([v^0]\mathcal T(v))^{-1}\mathcal T(v)$ acts by
$H(v;y)$. For $\epsilon=\pm1$ put
\[
 E_r^\epsilon=[z^r]\exp\left(\sum_{m>0}
    (-1)^{m-1}\mathsf X_{\epsilon m}z^m/m\right),\qquad
 d_m^\epsilon(A)=\frac{[P_m,A]}{Q^{\epsilon m}-1},\qquad
 \widehat d_m^\epsilon(A)=A P_m-d_m^\epsilon(A).
\]
Use the strip construction of~\eqref{dbr:strip} in both directions.
In each row take the indicated initial element and apply the
multiplier by replacing $\sum_{i\in I}V_i^m$ by $d_m^\epsilon$
and $\sum_{j\notin I}V_j^m$ by $\widehat d_m^\epsilon$.
\begin{equation}\label{dbr:both-strips}
\begin{array}{ccl}
 B_r(v)& E_r^+ &
 \displaystyle\prod_{i\in I} f(vV_i)
                 \prod_{i\in I,j\notin I} S_\omega(V_i/V_j)\\[4pt]
 \overline B_r(v)& E_r^- &
 \displaystyle\prod_{i\in I} f(vV_i/Q)^{-1}
                 \prod_{i\in I,j\notin I} S_\omega(V_j/V_i).
\end{array}
\end{equation}
This prescription uses no size for either alphabet. Indeed the
logarithm of each one-letter factor is a sum of nonzero powers and
each pair contributes powers $V_i^m V_j^{-m}$ with $m\ne0$ by
the theta product. For example, the power $(V_i/V_j)^m$, summed over
$i\in I,j\notin I$, acts by $d_m^\epsilon\widehat d_{-m}^\epsilon$.
On a strip of sign $\epsilon$, $V_i$ changes to $Q^\epsilon V_i$
for $i\in I$, so the commutator in $d_m^\epsilon$ gives exactly
the indicated sum. Right multiplication by $P_m$ inserts the
initial total, giving the complementary sum by subtraction.
The operations for a fixed sign commute.
Set both strips equal to $1$ at $r=0$ and to zero at $r<0$.

In rank $N$ both strips vanish for $r>N$. With $U=\prod_i X_i$,
the strip of size $N$ gives $B_N(v)=U F(v)$. Moreover
$\overline B_r(v)=B_N(v)^{-1}B_{N-r}(v)$ for $0\le r\le N$.
Indeed adding the complementary strip and subtracting one from
every row gives the downward strip. The ordinary multiplication
becomes $U^{-1}e_{N-r}(X)=e_r(X^{-1})$. The inverse factor $F(v)^{-1}$
acts at the final signature, leaving precisely the second multiplier
of~\eqref{dbr:both-strips}. Also $B_N(v)$ commutes with $B_r(v)$
at this same argument. In either order a strip $I$ contributes
$\prod_i f(vV_i)\prod_{i\in I}f(QvV_i)$ and the pair factor
is unchanged by simultaneous scaling.

For the universal formula temporarily use a symbol $U$ with
$U\mathsf X_m U^{-1}=\mathsf X_m$ and $U P_m U^{-1}=Q^{-m}P_m$.
This is a grading automorphism. Set $D_s=U F(vt^s)$. For a nonempty
partition $\lambda$ put $b=\ell(\lambda)$, $d=\lambda_1$. Order
the rows as $-b,\ldots,-1,1,\ldots,d$ and the columns as
$s=-b,\ldots,d-1$. Define
\begin{align*}
 M_{-i,s}&=D_s\,\overline B_{\lambda_i-i-s}(vt^s),&
 M_{j,s}&=B_{\lambda'_j-j+1+s}(vt^s),\\
 \mathcal M_\lambda(v)&=D_{-1}^{-1}\cdots D_{-b}^{-1}
       \det\nolimits_{\to} M,&
 \mathcal M_\varnothing(v)&=1.
\end{align*}
In $\det_{\to}$ alternate over the rows, multiplying in increasing
column order from left to right. Every term has $b$ copies of $U$
and $b$ of $U^{-1}$. Moving them to the right cancels all of them.
For example
\[
 \mathcal M_{(1)}(v)=\overline B_1(v/t)B_1(v)-F(v/t)^{-1}F(v).
\]

\begin{theorem}\label{thm:dell-hall-current}
The unique current in the completed level-zero elliptic Hall algebra
with spherical evaluations $J^{-1}\mathcal H_{p,\omega}(v)J$ in
all ranks is
\begin{equation}\label{dbr:hall-law}
 \mathcal U(v)=\sum_\lambda(-p)^{|\lambda|}\mathcal M_\lambda(v),
 \qquad
 \mathcal H_{\rm Hall}(v)=
 \bigl([v^0](\mathcal T(v)\mathcal U(v))\bigr)^{-1}
                  \mathcal T(v)\mathcal U(v).
\end{equation}
Its coefficients commute. At order $p^k$ each determinant has
size at most $k+1$. For $k,\ell\ge0$ we have
\[
 [p^k\omega^\ell v^j]\mathcal H_{\rm Hall}(v)
 \begin{cases}
 =0 & j<-\ell,\\
 \in F_{2k+2\ell+j} & j\ge-\ell ,
 \end{cases}
\]
where $F_D$ is the filtration of Lemma~\ref{rp:miki:sep}.
In the second case evaluation in any one rank
$N\ge\max(1,2k+2\ell+j)$ determines the coefficient among
elements of that filtered piece.
After evaluation in rank $N$, we obtain the
normalized theta product at oval~2 for $p=0$ and the elliptic
Ruijsenaars polynomial at oval~3 for $\omega=0$. At their
intersection we obtain the generating polynomial of the
Macdonald operators at oval~5.
\end{theorem}

\begin{proof}
We first identify the ordered minor at fixed rank. For the columns
$c_k$ of~\eqref{dbr:comp} write $A_s=\det(c_{N+s-1},\ldots,c_s)$.
Delete the following indices from $[-b,N+d-1]$, in the row order
specified above,
\[
 h_{-i}=\lambda_i-i,\qquad h_j=N+j-1-\lambda'_j .
\]
Write $A(h)$ for the determinant of the retained columns in decreasing
order times the sign sorting the gaps increasingly. Set $A(h)=0$
for repeated gaps. We claim that
$\rho_N(\mathcal M_\lambda)=J^{-1} A_0^{-1}A(h)J$.

Undo the change of basis. The matrix entry associated to gap $h$
and column $s$ is $B_{N+s-h}(vt^s)$, zero outside the index range
$[0,N]$. For sorted gaps we show $\det_{\to}M=A_{-b}^{-1}A(h)$
by induction on the number $L$ of gaps, allowing the right endpoint
$K=N-b+L-1$ to decrease. At $L=0$ both sides equal one. If $K$ is
a gap, its row forces the final factor $B_0=1$. Otherwise expand
$c_K$ by the right recurrence of~\eqref{dbr:comp}. Only replacements
by gaps survive. For the $i$th gap the factor
$B_{K-h_i}(vt^{K-N})$ is on the right. The recurrence sign has
exponent $K-h_i-1$ and sorting the replacement crosses
$K-h_i-1-(L-i)$ columns. This is the last-column expansion with
sign $(-1)^{L-i}$. Sorting distinct gaps gives the stated sign. For two equal
gaps the paired terms have opposite signs and identical factors
in each column. They cancel without any interchange of operators.
Finally $A_{s+1}=A_s B_N(vt^s)$, giving the inverse factors in
the stated order. For instance, the gaps for $\lambda=(1)$ are
$0,N-1$. At $N=2$ this leaves the columns $2,-1$ of
Section~\ref{dbr:transfer}.

It remains to check the weights. In independent power sums $x_m,y_m$
for $m>0$ let $C_\lambda(x,y)$ be the ordinary determinant with rows
$e_{\lambda_i-i-s}(y)$ and $e_{\lambda'_j-j+1+s}(x)$ in the same
order. Then
\[
 C_\lambda(x,y)=
 \exp\left(-\sum_{m>0}m\,\partial_{x_m}\partial_{y_m}\right)
 s_\lambda(x)s_{\lambda'}(y).
\]
Indeed in the two dual Jacobi-Trudi formulas extract the coefficients
of $z_j^{\lambda'_j}$ and $w_i^{\lambda_i}$ from the elementary
generating series times their Vandermonde factors. The derivatives
supply the cross product in the identity
\[
 \det\begin{pmatrix} w_i^{i+s}\\ z_j^{j-1-s}\end{pmatrix}
 =\prod_{i<k}(1-w_k/w_i)\prod_{j<k}(1-z_k/z_j)
       \prod_{i,j}(1-w_i z_j).
\]
Apply the same exponential of derivatives to the dual Cauchy identity
with parameter $-p$. Using
$e^{a\partial_x\partial_y}e^{cxy}=(1-ac)^{-1}e^{cxy/(1-ac)}$
at $a=-m$, $c=-p^m/m$ gives
\[
 \sum_\lambda(-p)^{|\lambda|}C_\lambda(x,y)=
 \frac{1}{(p;p)_\infty}
 \exp\left(-\sum_{m>0}\frac{p^m x_m y_m}{m(1-p^m)}\right).
\]
At $x_m=\sum Z_i^m$, $y_m=\sum Z_i^{-m}$ the triple product now
gives
\[
 \frac{\Delta_p(Z)}{\Delta_0(Z)}
 =(p;p)_\infty^{\binom{N-1}{2}}\sum_\lambda(-p)^{|\lambda|}
          C_\lambda(Z,Z^{-1}).
\]
The factor follows by separating the $N$ diagonal terms in $x_my_m$.
Multiply by $\det(Z_i^{N-j})$. The ordinary column recurrence with
$e_{N-r}(Z)=(\prod Z_i)e_r(Z^{-1})$ gives exactly the same deleted
columns as above. Apply the linear substitution
$\prod_i Z_i^{k_i}\mapsto\prod_i x_i^{k_i}\Theta_\omega(vt^{k_i}T_i)$
to the alternants, now using $x_i$ for the positions. This substitution
is made monomial by monomial, with one factor per row. It turns the
retained determinant into $A(h)$ and the initial staircase into $A_0$.
The scalar and the Vandermonde factors cancel on the left as
in~\eqref{dbr:pivot}. The normalized staircase contributes the
normalized $\mathcal T(v)$. Its constant coefficient factor also
cancels on the left, proving~\eqref{dbr:hall-law}.

At total $p$-degree $k$ only partitions of size at most $k$
occur. Since $b+d-1\le|\lambda|$, each individual determinant
has size at most $k+1$. The extracted zero mode is one at
$p=\omega=0$. Its inverse uses finite sums of products at each
bidegree, so the same bound applies to every determinant in
the normalization.

To prove the filtration estimate, give $p,v,w$ weights $2,1,1$,
respectively. By Lemma~\ref{rp:miki:sep} the cost of $P_m$ is
at most $|m|$. Thus in $\mathcal T$, $F$ and their inverses
each coefficient has cost at most its weight. A term of degree
$m>0$ in $v$ or $w$ in the logarithm of a one-letter factor uses
a power of absolute index $m$. Each operation $d_{\pm m}^\epsilon$
or $\widehat d_{\pm m}^\epsilon$ increases the cost by at most $m$.
For the pair factor, the powers $(V_i/V_j)^{\pm m}$ in
$\log S_\omega(V_i/V_j)$ are divisible by $\omega^m=(vw)^m$
after cancellation of $R_0$. This accounts for both operations
of cost at most $m$. The initial $E_r^\epsilon$ costs at most $r$
by its generating function.

In a nonzero term of $\det_{\to}M$ let $s_{-i}$ and $s_j$ be the
columns assigned to the negative and positive rows. The total
of the initial strip sizes is
\[
 2|\lambda|-\frac{b(b+1)}2-\frac{d(d-1)}2
       +\sum_{j=1}^d s_j-\sum_{i=1}^b s_{-i}
 \ \le\ 2|\lambda|.
\]
The maximum places the negative rows in the first $b$ columns.
Conjugation by $U$ only rescales the letters, and all powers of
$U$ cancel. The weight of $p^{|\lambda|}$ therefore covers the
initial strips. Multiplication, diagonal extraction and inversion
of a series with constant term one preserve the estimate. Finally
$p^k v^{j+\ell}w^\ell$ has weight $2k+2\ell+j$. This proves the
claim by Lemma~\ref{rp:miki:sep}. For example, equality of two
expressions in $F_5$ for $[p^2\omega v^{-1}]$ can be tested by
equality of their actions on all symmetric Laurent polynomials in
five variables.

Joint faithfulness gives uniqueness and, by
Theorem~\ref{thm:dell-full-quantum}, commutativity. At $p=0$ only
the empty partition remains. At $\omega=0$ the original row sum
has $n_i\in\{0,1\}$, yielding~\eqref{eq:daha-ers-spherical}.
Setting $p=0$ as well yields~\eqref{low:macrest}.
\end{proof}

\subsubsection{Generators and current relations}
The Hamiltonians alone generate a commutative subalgebra. The two
position operators complete the generating set.

\begin{corollary}\label{dbr:four}
At fixed $N$ the algebra $J(e_t\mathscr H e_t)[[p,\omega]]J^{-1}$
is topologically generated by
\[
 J\Big(\sum_i X_i\Big)J^{-1},\qquad
 J\Big(\sum_i X_i^{-1}\Big)J^{-1},\qquad H_1,\qquad H_{N-1}H_N^{-1},
\]
where $H_r=(-1)^r[v^r]\mathcal H_{p,\omega}(v)$.
\end{corollary}
\begin{proof}
Modulo $(p,\omega)$ these are the images of
$\mathsf X_1,\mathsf X_{-1},P_1,P_{-1}$. The four modes generate
at level zero by~\eqref{rp:miki:cycle}. The spherical quotient is
surjective. Subtract a polynomial in these generators representing the constant term and
repeat at each successive total degree. Completeness gives the claim.
The last generator is regular because $H_N$ is invertible.
\end{proof}

One can also use the Hamiltonian modes in place of the second
family of Hall generators. For $m>0$ put
\begin{align*}
 K_m&=-m(1-\omega^m)[v^m]\log\mathcal H_{\rm Hall}(v),\\
 K_{-m}&=-m(1-\omega^m)\omega^{-m}[v^{-m}]\log\mathcal H_{\rm Hall}(v).
\end{align*}
The division is exact in the formal ring and precedes
specialization. Both signs give $K_m=P_m$ at $p=0$ by the
formula for $\mathcal T$. In particular, one cannot recover the
negative modes by first discarding the negative powers of $v$.

To obtain defining relations in these modes, write
$R_m(\mathsf X,P)$ for the displayed extraction applied to
$\log\mathcal H_{\rm Hall}(v)-\log(\mathcal T(v)/[v^0]\mathcal T(v))$.
Use~\eqref{dbr:hall-law}, moving $U$ to the right first. Fix a
word representative for each coefficient of $R_m$ using only
positive powers of $p$. Put
\[
 P_m^{(0)}=K_m,\qquad
 P_m^{(a+1)}=K_m-R_m(\mathsf X,P^{(a)}),\qquad
 P_m^*=\lim_{a\to\infty}P_m^{(a)}.
\]
Use the presentation induced on the two axes by the toroidal
relations with~\eqref{rp:miki:cycle}. More precisely, take the
kernel of the free algebra map sending the two sets of letters to
$p_m$ and $\mathcal S_0(p_m)$, respectively. The map is onto
by the four generating modes. This specifies the relations in our normalization of the axes.
The lattice generators in \cite[Theorem~2]{RepS} carry their own
degree-dependent factors. In the induced relations replace each
$P_m$ by $P_m^*$. This gives a
presentation on $\mathsf X_m,K_m$ in the completion. Indeed each
iteration gains a power of $p$, so the substitution
$P_m\mapsto P_m+R_m$ on the completed free algebra has this two-sided
inverse. Transporting the closed ideal of relations proves the
assertion. In particular $[K_m,K_l]=0$. At fixed rank one must
transport the spherical evaluation ideal as well. For example, at rank $N$ one has $E_{N+1}^+=0$, while
this element acts by the determinant in rank $N+1$.

%% file: sections/rep-dell-position.tex
\subsection{A position realization from the marked theta pencil}
\label{dpos:sec}
We now construct the finite flag from the positions. We keep $0<|p|<1$, work formally in $\omega$, and study
the translated position diagonals. All identities act on meromorphic
germs on the cover, with the multipliers of Section~\ref{rep:1}.
We take $Q,t$ generic and independent modulo $p^{\mathbb Z}$.

\subsubsection{The two sheets}
Use the last two zeros $a=b_{N-1}$ and $b=\kappa_N^{-1}$ from
the flag in~\eqref{drow:suffix}. The two divisors $[a]+[b]$ and
$[Qa]+[Q^{-1}b]$ have the same sum on the elliptic curve.
They give the degree-two function
\[
 g(x)=\frac{\Theta_p(x/(Qa))\,\Theta_p(x/(Q^{-1}b))}
            {\Theta_p(x/a)\,\Theta_p(x/b)},\qquad
 \mathsf X_i=g(x_i),\qquad v_i=\mathsf X_i^{-1}.
\]
Allow poles at $x_i\in Q^{\mathbb Z}\{a,b\}$ and
$x_ix_j\in Q^{\mathbb Z}ab$ on the elliptic curve for $i\ne j$.
This removes the second sheet $x_j=ab/x_i$ of $g(x_i)=g(x_j)$
and retains the generic points of every translated diagonal.

The finite Hecke operators are
\[
 \mathsf T_i=t+\frac{t\mathsf X_i-\mathsf X_{i+1}}
                       {\mathsf X_i-\mathsf X_{i+1}}(s_i-1).
\]
Indeed these are the operators of Section~\ref{low:5} in the
independent variables $\mathsf X_i$. In the variables $v$ they
are exactly the $L_i$ of Section~\ref{dbr:ord}. The shift $T_i$
sends $g(x_i)$ to $g(Qx_i)$. The pair $(g(x),g(Qx))$ has an
irreducible equation of bidegree $(2,2)$. To see this, the two
involutions on the source are $x\mapsto ab/x$ and
$x\mapsto Q^{-2}ab/x$. They differ, so the pair separates
generic points, and each projection has degree two. In particular
one cannot take the mixed relation for these marked coordinates
to be the ordinary multiplicative shift of $\mathsf X_i$.

\subsubsection{The residue condition on the ordered action}
Write $e$ for ordinary averaging over permutations. The spherical
operators in this paragraph act on symmetric inputs. Write $A_r$
for the elementary operators obtained by~\eqref{dbr:loglaw} from
$\mathcal H_{p,\omega}$ in position variables, before the change
of basis by $J$. Here the expansion is in $\omega$ alone.
Let $\mathbf b(v)$ be the row of the coinvariant basis chosen in
Section~\ref{dbr:section}, and let $\pi_v$ extract its symmetric
coefficients. Thus $\mathbf b(v)\pi_v=1$ and $\pi_v\mathbf b(v)$
is the identity on columns of symmetric functions.

The pencil also gives a residue interpretation of the pairing
used to choose this basis. For homogeneous polynomials $f,h$ of
the same degree, put $v(x)=1/g(x)$. Then
\[
 (f,h)_0=2^{-N}
 \sum_{x_i\in v^{-1}(0)}
 \operatorname{Res}_{x}
 f(v_1,\ldots,v_N)h(v_1^{-1},\ldots,v_N)
 \prod_i\frac{dv_i}{v_i}.
\]
Take these residues on the product of the original curves before
removing the marked divisors. Each of the two zeros of $v$ is simple.
Using $v_i$ as local coordinates gives the same constant term at each
of the $2^N$ choices. The Hecke average and the exponent filtration
in Section~\ref{dbr:section} then specify the lift.

\begin{proposition}\label{dpos:mark}
The operators
\[
 \mathsf Y_j^{a,b}=\mathbf b(v)M_j(A)\pi_v
\]
commute and satisfy the second Bernstein relation with the
$\mathsf T_i$. Their normalized spherical theta product is
$\mathcal H_{p,\omega}$. Every word in the two invertible families
and the finite Hecke generators has, coefficientwise in $\omega$,
at most simple graph poles along $x_i=Q^\ell x_j$. In a pair of
graphs related by the reflection fixing the chosen lift, the
principal parts cancel.
\end{proposition}
\begin{proof}
For $r=T^{\ell(\epsilon_j-\epsilon_i)}s_{ij}$ the exact lift
$x_i=Q^\ell x_j$ is fixed pointwise. In the conventions of
\eqref{rep:1-product} the coefficients of graphs $w$ and $rw$
can be compared there. Consider the two residue conditions on
sums $\sum_w c_w w$ as in
\cite[Definition~1.3]{RepGKV} and \cite[\S\S5--6]{RepR}.
They are closed under products. Indeed in the coefficient of a
graph $z$ pair the two terms with first graph $w,rw$. For
$q=w^{-1}z$ and $r'=w^{-1}rw$ they are
\[
 c_w w(h_q)+c_{rw}r w(h_{r'q}).
\]
The two right factors have equal principal parts since reflection
reverses the normal direction and $h_q+h_{r'q}$ is regular at the
transported wall. Thus the double pole cancels. Adding the terms
for $rz$ gives $c_w f+c_{rw}r(f)$ with
$f=w(h_q+h_{r'q})$ regular. This sum is regular since $f-r(f)$
vanishes on the wall. The calculation is divisorial. On a smooth
chart regularity of the resulting action on regular germs extends
through the intersections by normality.

The operators $D_r e$ pass this test. At $x_i=x_j$ exchange the two
shift indices in~\eqref{eq:qup-dell-current}. Alternation reverses
the numerator and the right averaging identifies the inputs.
Equal indices give zero numerator there. Inverting $D_0 e=e+O(\omega)$
in the symmetric corner gives $H_r e$, and hence $A_r e$, in the
same order. The inverse of $A_N$ is the inverse total translation
times $t^{-\binom N2}$.

The coefficient maps $\pi_v$ are alternating divided differences
in $v$, by the dual basis formula of Section~\ref{dbr:section}.
Each factor $(1-s_i)/(v_i-v_{i+1})$ passes the test, since the other
component of $v_i=v_{i+1}$ was removed. The two identities for
$\mathbf b(v),\pi_v$ follow on distinct orbits and extend to
regular germs by this calculation. Matrix substitution now proves
commutativity, the Bernstein relation and the theta identity as
in Section~\ref{sec:dell-bernstein}. The inverse matrices use only
$A_N^{-1}$ as an additional denominator. Closure proves the assertion
for all words.
\end{proof}

For example, if $F=\sum_w c_w w$ then its mixed commutator is
\[
 [F,\mathsf X_j]=\sum_w c_w\big(w(\mathsf X_j)-\mathsf X_j\big)w .
\]
The differences on paired graphs agree along the diagonal. In two
particles the divided difference in $\pi_v$ is explicitly
$(1-s_1)/((1+t)(v_1-v_2))$ for the column $v_1-tv_2$.
A different phenomenon occurs at an interaction zero.
Put $u=x_1/x_2$. In the coefficient of $T^{(2,-1)}$ in $H_1$
the direct shift starts at $\omega^2$. To first order only the
inverse of the zero mode contributes, giving
\[
 [\omega T^{(2,-1)}]H_1
 =-t^{-1}\frac{\Theta_p(t^2u)\Theta_p(tQ^2u)}
                  {\Theta_p(u)\Theta_p(Q^2u)} .
\]
It is generically nonzero at $u=t^{-1}$, where the forward
one-particle coefficient at $\omega=0$ vanishes. Imposing the
old interaction zero at every order would exclude this Hamiltonian.
The position realization depends on its pencil.

%% file: sections/oval-2-dual-elliptic-rs.tex
\section[Dual elliptic Ruijsenaars]{Elliptic difference opers and dual elliptic Ruijsenaars}
\label{sec:oval2}
At degree one, the zeros of the top elliptic Wronskian determine the
magnetic Ruijsenaars level, and the kernel lines at these zeros give
the electric Ruijsenaars matrix. For the quantized magnetic particles,
Theorem~\ref{thm:dual-all-rank-pieri} gives a joint polynomial
eigenbasis and a vertical-strip Pieri rule in every rank at generic
shift and coupling.

\subsection{Elliptic transfer matrices and the dual Ruijsenaars problem}
Baxter's 1973 analysis of the eight-vertex transfer matrix linked an elliptic
lattice model to the XYZ spin Hamiltonian \cite{HistBaxter}.
In the 1990s Felder's elliptic quantum groups gave an algebraic setting for face
weights that depend on a height as well as on a spectral difference
\cite{HistFelder}. Felder and Varchenko constructed commuting transfer
matrices and Bethe vectors in this setting. Their construction includes
eight-vertex and interaction-round-a-face specializations and also
produces eigenfunctions of the two-body Ruijsenaars difference
operator \cite{FVB}. The auxiliary weight space and the dependence
on the dynamical variable are part of the definition of these transfer
matrices.

The particle Hamiltonians in the magnetic frame of this oval are
elliptic in the momenta. They arise in the coordinate-nodal limit of
the KS current \cite{KS}. Zotov proved classical
Liouville integrability of this degeneration for any number of particles
\cite{ZotovKS2026}. At the quantum level Mironov, Morozov
and Zenkevich related the dual spectral problem to elliptic symmetric
functions, and Grekov and Zotov studied the operators using a
Cherednik construction \cite{QUpMMZ,DualCMGZ}. The relation between
the degenerate current and the bispectral eigenfunctions involves
a conjugation of symmetric functions \cite{QUpMM}. In the oper
description developed by Zeitlin and the author, balancing the degrees of the
cyclic sections gives auxiliary zero weight. Varying their flat
coefficient line over the Picard curve gives the dynamical parameter
\cite{KZell,KZrank}. Comparing
with a particular lattice transfer matrix requires matching these
boundary data.

\par\smallskip\noindent\textbf{Summary of the results.}
In rank two the elliptic difference oper relates the scalar Bethe
equations of the dynamical XYZ model to the classical dual elliptic
Ruijsenaars system. The flat coefficient line of the Bethe vector gives
the Felder-Varchenko parameter, and a nontorsion translation enforces
zero auxiliary weight (Theorem~\ref{thm:oval-two-weight}).
Section~\ref{sec:dual-ers-periodic-xyz} matches the four eigenlines
of the periodic two-site XYZ transfer matrix with their Bloch data.
Characterizing the generic oper data that realize a prescribed vertex
boundary remains open.

In every rank the nested Bethe equations reconstruct the split oper
from its normalized principal Wronskians on the nonresonant chart
with simple admissible roots (Proposition~\ref{prop:mon-dual-inverse}).
For degree-one columns the top Wronskian gives all $N$ Hamiltonians
of the magnetic, dual elliptic Ruijsenaars system. Its zeros and
their conjugate momenta give an oper proof of Zotov's Liouville
integrability theorem (Theorem~\ref{thm:zotov-oval2} and
Proposition~\ref{prop:oval2-wronskian-integrability}). The same
zeros give the electric particle positions at oval~3. On the regular
marked chart the kernel lines there recover the ordinary elliptic Ruijsenaars
matrix and determine all its Hamiltonians
(Propositions~\ref{prop:oval-two-kernel-lax}
and~\ref{prop:mirror-ers-electric-levels}).

At the position degeneration of DELL the support normalizes to
an elliptic graph. The ratios of the $N$ fiber identifications
at the nodes give the angles conjugate to the independent zeros
of the Wronskian (Theorem~\ref{par:angles}). The fixed product
leaves $N$ choices for the omitted twist on the regular chart.

For the quantized magnetic system at generic shift and coupling,
Theorem~\ref{thm:dual-all-rank-pieri} proves that the normalized
Hamiltonians commute to every order in the momentum elliptic
parameter. Its Pieri rule gives a joint polynomial eigenbasis in
each homogeneous degree for any number of particles.

At $p=0$ the spherical DELL current of
Theorem~\ref{thm:dell-hall-current} reduces to a theta product
divided by its zero mode. Conjugating the ordinary DAHA action by
the change of basis~\eqref{eq:daha-dual-lift} gives a faithful
action on ordered Laurent polynomials completed in $\omega$
(Theorem~\ref{thm:daha-dual-ers}). On the symmetric summand the
power sums of the conjugated Cherednik operators realize the
Cartan modes of the elliptic quantum toroidal algebra. Their
closed image is the commutative algebra generated by the $N$
normalized Hamiltonians and the inverse determinant
(Theorem~\ref{rp:edim:th:cartan}).

The root currents of Proposition~\ref{rp:edim:prop:root} enlarge
this image to the conjugate of the completed spherical DAHA.
Even for two particles the transported position sum differs from
the raising mode in the monic basis~\eqref{eq:daha-dual-two}.
Ordinary multiplication by the determinant and its inverse belongs
to the image, but multiplication by $e_r(X)$ for $1\le r<N$ does
not (Corollary~\ref{rep:wall-proper}).

With an auxiliary elliptic coordinate, the Laumon matrix intertwines all vertical strips
over both parameter curves (Theorem~\ref{rp:dynamical:global}).
Their reversal gives the mixed bracket in
Proposition~\ref{rp:dynamical:bracket}. These results hold for every
$N$. The dynamical coordinate here compensates a change of lift of
the particle parameters. The Picard variable of the spin problem
above describes the flat line in the oper.

\subsection{The elliptic difference oper and its two flags}
\label{sec:dual2-reconstruction}\label{sec:diamond-elliptic-difference}
The base is $\mathcal E=\mathbb C^\times/\omega^{\mathbb Z}$,
$0<|\omega|<1$. Fix $t_q([z])=[qz]$ with $q^n\notin\omega^{\mathbb Z}$
for $n\ne0$, and let $Tf(z)=f(qz)$. We use inverse transport, so the
fiber over $qz$ is carried to the fiber over $z$
\cite{IntroKSZ,IntroFKSZ,KZell}.

\begin{definition}\label{def:elliptic-curve-oper}
An elliptic difference oper of rank $N$ in the holomorphic chart consists
of a holomorphic bundle $V$ on $\mathcal E$, an invertible holomorphic
map $A:t_q^*V\to V$, and a full flag of subbundles
$0=V_0\subset V_1\subset\cdots\subset V_N=V$, with
$\operatorname{rk}V_i=i$. Put $G_i=V_i/V_{i-1}$. We require
$A(t_q^*V_i)\subset V_{i+1}$ and that the induced line maps
\[
 \beta_i:t_q^*G_i\longrightarrow G_{i+1},\qquad 1\le i<N ,
\]
be generically isomorphisms. Their zero divisors prescribe the oper
singularities in the respective simple-root colors. A Miura oper also
has a full flag $F_\bullet$ with $A(t_q^*F_i)=F_i$. Isomorphisms
intertwine the transports and carry each marked flag to its counterpart.
For an $\mathrm{SL}(N)$-oper we also fix a horizontal determinant
trivialization.
\end{definition}

\begin{definition}\label{def:elliptic-split-twist}
A split $Z$-twist consists of an ordered decomposition into flat lines
and a constant lift of translation on each summand. Fix lines $B_a$ with multipliers
$b_a$ around $z\mapsto\omega z$. In their chosen frames the
identifications $t_q^*B_a\simeq B_a$ act by constants
$x_a\in\mathbb C^\times$. Thus
\[
 V=\bigoplus_{a=0}^{N-1}B_a,\qquad A=Z=\operatorname{diag}(x_0,\ldots,x_{N-1}),
 \qquad F_{N-j}=\bigoplus_{a=j}^{N-1}B_a .
\]
In a meromorphic frame changed by $g$ the same inverse transport is
$g(z)Zg(qz)^{-1}$, with the period multipliers transformed as well.
The $b_a$ specify the elliptic bundle and the $x_a$ specify its chosen
translation lift.
\end{definition}

Give the oper line $L=V_1$ the multiplier $\ell z^d$, hence
$\deg L=-d$. An embedding $s:L\hookrightarrow V$ is an ordered column
with components $s_a\in H^0(\mathcal E,B_a\otimes L^{-1})$ having no
common zero. In period frames these spaces are
\[
 \Theta_{d,\gamma_a}=\{f\in\mathcal O(\mathbb C^\times):
       f(\omega z)=\gamma_a z^{-d}f(z)\},\qquad \gamma_a=b_a/\ell ,
\]
where $d\ge1$ and the lifts of the multipliers are fixed.
In the determinant-one frame $\prod_a x_a=\prod_a b_a=1$.
The images of $L,t_q^*L,\ldots,(t_q^{j-1})^*L$ transported to $V$
have local columns $s,ZT s,\ldots,Z^{j-1}T^{j-1}s$.
If their top determinant is generically nonzero, their spans have
generic ranks $1,\ldots,N$. Their saturations give the flag $V_j$
on the whole curve. Indeed, intersecting a generic span with the
local bundle lattice gives a submodule with torsion-free quotient,
hence a subbundle. Transport takes the $j$th span into the $(j+1)$st
and the last translated column induces $\beta_j$ on the graded lines.

Project these columns to $V/F_{N-j}$. Writing the translates as rows gives
\[
 D_j=\det_{0\le b,a<j}\big[x_a^b T^b s_a\big],\qquad
 D_0=1,\qquad C_j=q^{-d j(j-1)/2}\prod_{a<j}\gamma_a .
\]
Thus $D_j\in\Theta_{jd,C_j}$. On the chart where the proper spans
have full rank in every fiber, $D_j=0$ for $j<N$ is the failure of
transversality of $V_j$ to $F_{N-j}$, and supplies a divisor of Bethe
roots. The top determinant measures the oper singularities.
For instance, assume its zeros are simple and are disjoint from those
of $D_{N-1}$. Away from the top zeros all $N$ rows are independent,
and at each top zero an $(N-1)$-row minor is a unit. Thus every proper
span is a subbundle. In the resulting cyclic bases $\beta_j$ is an
isomorphism for $j<N-1$, while $\operatorname{div}(\beta_{N-1})
=\operatorname{div}(D_N)$. Locally this follows by wedging the last
transported column with the first $N-1$ independent columns.
This is the prescribed end-color singularity used below.

For $1\le r\le k<N$, let $H_r^{(k)}$ contain the first $r$ rows and
the columns $0,\ldots,r-2,k$; set $H_{k+1}^{(k)}=D_{k+1}$.
Its multiplier divided by $C_r$ is $\gamma_k/\gamma_{r-1}$.
Condensation of the minor on $0,\ldots,r-1,k$ gives
\begin{equation}
 x_kD_r T H_r^{(k)}-x_{r-1}(T D_r)H_r^{(k)}
       =H_{r+1}^{(k)} T D_{r-1}.
 \label{eq:mon-dual-triangle}
\end{equation}
At $k=r$ these are the adjacent $QQ$ identities. Evaluating there at
a root $u$ of $D_r$ and its backward translate gives the nested equations
\begin{equation}
 \frac{x_r}{x_{r-1}}
 \frac{D_{r+1}(u)D_{r-1}(qu)D_r(q^{-1}u)}
      {D_{r+1}(q^{-1}u)D_{r-1}(u)D_r(qu)}=-1 .
 \label{eq:mon-dual-bethe}
\end{equation}
The top section $D_N$ carries the site data. One can equivalently set
the last normalized $Q_N$ equal to one and insert $D_N$ as the end
source. The raw-minor convention keeps the lifted characteristics visible.

\subsection{Reconstructing all columns, in their prescribed theta spaces}
The adjacent completion in the elliptic difference draft
\cite[Proposition~4.2, p.~9]{KZell} yields one missing minor. To recover a column one must
solve several such equations with its twist held fixed. The compatibility
for the next equation is a consequence of the previous one.

\begin{proposition}
\label{prop:mon-dual-inverse}
Prescribe nonzero $D_r\in\Theta_{rd,C_r}$ with the characteristics above,
including the section $D_N$. Assume the zeros of each $D_r$ for
$0<r<N$ are simple, disjoint from their one-step translates, and that
all factors in \eqref{eq:mon-dual-bethe} are nonzero at the stated
arguments. Suppose $\gamma_k/\gamma_l\notin\omega^{\mathbb Z}$ for
every $k\ne l$. Then the nested equations are necessary and sufficient
for a unique ordered tuple $s_a\in\Theta_{d,\gamma_a}$ whose principal
minors are these specified sections. Projectivizing the $D_r$ amounts
to independent constant rescalings of the columns, with the product
fixed if the top section is normalized.
\end{proposition}
\begin{proof}
Fix $k$ and suppress the superscript. Starting with
$H_{k+1}=D_{k+1}$, solve \eqref{eq:mon-dual-triangle} downwards in
$r$. At a zero $u$ of $D_r$, the needed compatibility, in a form
that permits $H_{r+1}$ to vanish there, is
\[
 x_k H_{r+1}(u)D_{r-1}(qu)D_r(q^{-1}u)
 +x_{r-1}H_{r+1}(q^{-1}u)D_{r-1}(u)D_r(qu)=0 .
\]
At $r=k$ this is the assumed Bethe equation. If $r<k$, evaluate the
already solved equation for $r+1$ at $q^{-1}u$. Its right hand side
contains $D_r(u)=0$, giving
\[
 x_k D_{r+1}(q^{-1}u) H_{r+1}(u)
  =x_r D_{r+1}(u)H_{r+1}(q^{-1}u).
\]
Multiplying the original level-$r$ Bethe equation by the appropriate
value of $H_{r+1}$ now gives the desired compatibility. The only
divisions here are by the prescribed nonvanishing neighbor factors.

To solve at level $r$, divide by $D_r T D_r$ and put $g=H_r/D_r$.
Write the right side as
\[R=H_{r+1}TD_{r-1}/(D_rTD_r).\]
It is a section of the flat
line of multiplier $w=\gamma_k/\gamma_{r-1}$. With $g$ allowed simple
poles only at the roots $u$, its principal parts there are determined by
$-x_{r-1}g$. The displayed compatibility says that $x_kTg$ supplies
exactly the required parts at $q^{-1}u$ as well. Because the flat
line of multiplier $w$ is nontrivial, both its $H^0$ and $H^1$
vanish. The prescribed parts therefore lift uniquely to $g$, and
the remaining holomorphic error $x_kTg-x_{r-1}g-R$ vanishes.
Thus $H_r=D_rg$ is holomorphic with the required characteristic.

Start with $s_0=D_1$. Having constructed columns through $k-1$,
set $s_k=H_1$ by this descent. For these actual columns the mixed
determinants satisfy \eqref{eq:mon-dual-triangle}. Ascending in $r$,
the identity determines the next mixed determinant as a meromorphic
section by division by $TD_{r-1}$. It agrees with the one constructed
in the descent, hence agrees holomorphically. At the last step the
actual top minor is the prescribed $D_{k+1}$. Induction proves existence;
the same descent fixes every column of any other completion. If
$D_j$ is rescaled by $b_j$, the rescaling of $s_a$ is $b_{a+1}/b_a$,
with $b_0=1$.
\end{proof}
This is a global statement on the elliptic curve for this open chart.
It includes data prescribed by roots after the Abel characteristics
and section normalizations have been supplied. When the relative flat
line is trivial, the twist determines whether the period and constant
terms give obstructions, as we explain below. Common shifted zeros
change the pole matching. The argument does not classify those collisions
or arbitrary singular weights requiring removal of common factors from
the raw minors.

For example at $N=3$ recover $s_1$ from $D_2$ and $D_1$. Set $H_3=D_3$;
the $r=2$ relation gives $H_2$. The previously untested condition
for recovering $s_2$ is the pole match at $D_1(u)=0$ for
$x_2 D_1T s_2-x_0 (TD_1)s_2=H_2$. But
$x_2D_2(q^{-1}u)H_2(u)=x_1D_2(u)H_2(q^{-1}u)$, exactly the factor
needed to reduce this pole match to the $D_1$ Bethe equation.
The same propagation is what makes the argument work for arbitrary $N$.
\subsection{Zero auxiliary weight and the Felder-Varchenko dressing in rank two}
In rank two the zero-weight condition follows from the degrees of two
line bundles before one writes a Bethe equation.
\begin{theorem}\label{thm:oval-two-weight}
Let $(V,A,L,F)$ be a holomorphic Miura $\mathrm{SL}(2)$ difference oper
on an elliptic curve with infinite-order translation $t_q$. Assume
that $L$ and the invariant line $F$ are generically transverse. Let $K$
be the total multiplicity of the zeros of the oper wedge and $d$ the
total multiplicity of the zeros of $L\to V/F$. Then
$K-2d=2\deg F=0$.
\end{theorem}
\begin{proof}
Write $D_{\rm op}$ for the divisor of the oper wedge and $D_B$ for the
divisor of the projection. The first section takes values in
$\det V\otimes L^{-1}\otimes(t_q^*L)^{-1}$, and
$V/F\simeq F^{-1}$. Hence
\[
 \mathcal O(D_{\rm op})\simeq L^{-1}\otimes(t_q^*L)^{-1},
 \qquad \mathcal O(D_B)\simeq L^{-1}\otimes F^{-1}.
\]
Taking degrees gives $K=-2\deg L$ and $d=-\deg L-\deg F$.
Since $A|_{t_q^*F}$ is invertible, $t_q^*F\simeq F$. If $t_q$ is
translation by $\gamma$, the Abel sums of $F$ and $t_q^*F$ differ
by $(\deg F)\gamma$. Infinite order therefore implies $\deg F=0$.
\end{proof}
Thus the total site weight equals twice the number of Bethe roots,
counted with multiplicity.

For the rank-two formulas order the components of the oper column as $(Q,P)$,
take $(x_0,x_1)=(\zeta^{-1},\zeta)$, and orient the prescribed
wedge as $\rho=-D_2$. Then $F$ is the $P$ summand and projection of
$L$ to $V/F$ gives $Q$. With a fixed lower theta section $Q$, twist $\zeta$, and prescribed
wedge $\rho$, the split equation and its root condition read
\begin{align}
 \zeta^{-1}P(z)Q(qz)-\zeta P(qz)Q(z)&=\rho(z),\nonumber\\
 \frac{\rho(u)}{\rho(q^{-1}u)}
 &=-\zeta^{-2}\frac{Q(qu)}{Q(q^{-1}u)},\qquad Q(u)=0.
 \label{eq:diamond-ranktwo-ell}
\end{align}
Suppose the roots of the normalized $Q$ are simple and admissible in
the prescribed Abel fiber. If the multiplier $w$ of $P/Q$ lies outside
$\omega^{\mathbb Z}$, Proposition~\ref{prop:mon-dual-inverse} determines
$P$ uniquely.

\paragraph{A trivial relative line.}
When $w=\omega^m$, write $P=z^mQf$ with $f$ elliptic. Then
\[
 \zeta^{-1} f(z)-\zeta q^m f(qz)=R(z),\qquad
 R(z)=\frac{z^{-m}\rho(z)}{Q(z)Q(qz)} .
\]
Take residues with respect to $dz/z$. By \eqref{eq:diamond-ranktwo-ell}
the residues of $R$ at $u$ and $q^{-1}u$ are respectively
$\zeta^{-1}c_u$ and $-\zeta q^m c_u$, where
\[
 c_u=\frac{\zeta u^{-m-1}\rho(u)}{Q'(u)Q(qu)} .
\]
The residue theorem gives $(\zeta^{-1}-\zeta q^m)\sum_u c_u=0$.
If $\zeta^2q^m\ne1$, elliptic Mittag-Leffler therefore gives a function
$f_0$ with the prescribed simple principal parts at the roots $u$ and
no other poles. The difference
$C=R-\zeta^{-1}f_0+\zeta q^m f_0(qz)$ is holomorphic, hence constant.
Thus $f=f_0+C/(\zeta^{-1}-\zeta q^m)$ solves the equation.
Two solutions have the same principal parts, and the only constant
solving the homogeneous equation is zero.

This argument also applies at each step of
Proposition~\ref{prop:mon-dual-inverse} for which
$\gamma_k/\gamma_{r-1}=\omega^m$. Substitution of $g=z^m f$ gives
\[
 x_kq^m f(qz)-x_{r-1} f(z)
 = z^{-m}\frac{H_{r+1}TD_{r-1}}{D_rTD_r}.
\]
The pole matches proved there make the sum of the prescribed residues
zero if $x_kq^m\ne x_{r-1}$. Under this condition at every such step,
the same constant correction gives existence and uniqueness. In rank two the simultaneous resonance
$w=\omega^m$, $\zeta^2q^m=1$ leaves both a residue condition and a
constant condition. Section~\ref{sec:dual-ers-periodic-xyz} distinguishes
the fixed split problem there from the extension problem.

Away from simultaneous resonance, \cite[v6, Lemma~2.5, p.~6]{KZrank} identifies
the full automorphism group of the fixed split connection with
$T=\{\operatorname{diag}(a^{-1},a)\}$. An off-diagonal intertwiner
would have translation-invariant divisor and would be a monomial
with precisely the excluded characteristic and twist. Consequently
the normalized pairs modulo $T$ parametrize both marked oper lines
and admissible Bethe divisors in the fixed Abel fiber. This is an
isomorphism of the described sets of isomorphism classes.

In additive notation put $q=e^{2\pi i\gamma}$ and write $\vartheta$
for the odd theta function. The independent Felder-Varchenko
coefficient variable $\lambda$ parametrizes the universal flat
line in the FV coefficient formula \cite{FVB} over $\mathcal{E}$, whose normalized residue kernel is
\[
 \Phi(v,\lambda)=\frac{\vartheta'(0)\vartheta(v+\lambda)}
                         {\vartheta(v)\vartheta(\lambda)}.
\]
The rank-two calculation realizes the highest-weight factor by translated
sections of the inverse determinant of cohomology of the Poincar\'e line.
With a choice of Bloch framing it is
\begin{equation}
 g_c(\lambda)=e^{c\lambda}\prod_{r=1}^d\vartheta(\lambda-r\gamma),
 \qquad
 \frac{g_c(\lambda+\gamma)}{g_c(\lambda)}
 =e^{c\gamma}\frac{\vartheta(\lambda)}{\vartheta(\lambda-d\gamma)} .
 \label{eq:diamond-FV-dress}
\end{equation}
The two unwanted transfer terms sample $g_c$ at
$\lambda+(d-1)\gamma$ and $\lambda+(d+1)\gamma$.
Applying~\eqref{eq:diamond-FV-dress} twice cancels their dynamical
theta quotient. The resulting scalar Bethe equation has twist
$\zeta^2=e^{2c\gamma}$. The eigenfunction retains its dependence
on $\lambda$. The two divisor identities above fix the Picard class
of the root line $F^{-2}$ once the oper and Bethe divisors have been
prescribed. The comparison at this stage is scalar.
The identity-boundary two-site solution uses the resonant completion. The odd sector of the $\sigma^z$ boundary requires a different lift, computed in Section~\ref{sec:diamond-signed-bloch}.
For a general eight-vertex matrix with a nonzero double-spin-flip entry,
a diagonal vertex twist $\operatorname{diag}(\zeta,\zeta^{-1})$
commutes in tensor square with that entry only if $\zeta^4=1$.

A full elliptic difference correspondence would identify the actual
oper modification kernels, including both flag boundaries and their
moment shifts, with the Felder-Varchenko action. It would reconstruct
compatible higher-rank flags for the prescribed site weights and identify
the transfer spectrum with specified boundary and Bloch data.
A map of Poisson fibers to eRS addresses a separate part of the diamond.

\subsection{Weight balance and the dynamical Picard variable}
There is a type-$A$ degree calculation common to all the curve models. In a regular $QQ$ system write $n_i=\deg Q_i^+=\deg Q_i^-$, with $n_0=n_N=0$ and $k_i=\deg\Lambda_i$. On an elliptic difference curve, the two summands on the left are sections of degree $2n_i$, and the right has degree $k_i+n_{i-1}+n_{i+1}$. The differential expression in a flat theta frame has the same degree because the canonical bundle is trivial and the connection terms cancel the inhomogeneous multiplier. Thus
\[
  2n_i-n_{i-1}-n_{i+1}=k_i,\qquad
  \sum_i k_i\varpi_i-\sum_i n_i\alpha_i=0 .
\]
The second formula follows by pairing the indicated weight with every simple coroot. The equality of the two minor degrees is essential. In the common degree-$d$ split chart $n_i=id$, the only source has $k_{N-1}=Nd$ in the principal-minor convention. Dynkin reversal moves this source to the first color. On a noncompact rational or trigonometric curve, exponent and degree contributions at infinity must be included before applying a degree count. On the DELL surface the retained-column degeneracy has length $N-1$; the elliptic-curve calculation does not turn that length into a Bethe weight.

For rank two the oper proof gives the stronger equality $K-2d=2\deg F$ before trivializing the degree of the invariant Miura line. The universal Poincar\'e kernel is meromorphic in an independent $\lambda\in\operatorname{Pic}^0(\mathcal{E})$. If $g$ is the highest-weight dressing, the unwanted coefficient in the Felder-Varchenko transfer calculation vanishes when
\begin{gather*}
 \mathcal B_i(\boldsymbol t)\mathcal A_g(\lambda)=1,\\
 \mathcal A_g(\lambda)=
 \frac{\vartheta(\lambda+(d-1)\gamma)\vartheta(\lambda+d\gamma)}
      {\vartheta(\lambda)\vartheta(\lambda-\gamma)}
 \frac{g(\lambda+(d-1)\gamma)}{g(\lambda+(d+1)\gamma)} .
\end{gather*}
Here $\mathcal B_i$ is the site and root product in the XYZ equation; the two arguments of $g$ differ by two weight steps. In the second diagonal contribution the highest-weight coefficient is $\vartheta(\lambda+(d-K)\gamma)/\vartheta(\lambda+d\gamma)$. With $K=2d$ this supplies the factor that combines with the $d-1$ exchanges to give the first quotient above. Substitution of the translated determinant section in \eqref{eq:diamond-FV-dress} twice gives $\mathcal A_{g_c}=e^{-2\gamma c}$. Thus the scalar equation is $\mathcal B_i=e^{2\gamma c}$, even though its eigenfunction lives over the whole Picard base. The fixed oper assigns the flat class of its root line. Varying $\lambda$ over all flat lines and then evaluating the transfer coefficients explains which parameter is dynamical and which multiplier remains after cancellation. This geometric derivation and the rank-two divisor calculation are from the joint elliptic project \cite{FVB,KZrank}. A corresponding multivariable determinant dressing on the full dynamical Cartan torus would be needed for an analogous calculation of higher-rank transfer coefficients.
\subsection{Hecke modification of a Bethe root}
There are two ways in which a flat line enters the rank-two calculation. One can vary the coefficient of the Bethe vector in a family on the Picard variety. One can also change the Miura line of an individual oper by replacing its lattice at two points. The latter operation gives a geometric origin for the step of a dynamical difference operator. We describe the rank-two construction of \cite{KZrank} in local coordinates.

Let $b$ be a simple contact of the oper line $L$ with its invariant line $F$ and let $a$ be a transverse point. At $b$ keep a generator $s$ of $L$ and allow a simple pole in a generator $f$ of $F$. In a local parameter $u$ one can write $s=f+u e$ in a suitable frame. The lattice spanned by $u^{-1}f,s$ has the original determinant, since $u^{-1}f\wedge s=f\wedge e$. At $a$ choose a nonzero principal part of a map $F\to L$. It belongs to the one-dimensional vector space
\[
 L_a\otimes F_a^{-1}\otimes T_aE.
\]
In a frame $(s,f)$ replace the generator $f$ by $f+(c/u)s$, keeping $s$, with $c\ne0$. This replacement preserves the determinant and makes the intersection with the rational line $F$ equal to $uF$. A change of the lift of the principal part adds a regular multiple of $s$, giving the same lattice. The saturated lines and their relative-position divisor are therefore
\[
 L'=L,\qquad F'=F(b-a),\qquad D_B'=D_B-[b]+[a].
\]
Transport the rational connection across the identity on the generic fiber. The determinant line and the saturation of $L$ have not moved, so the oper wedge has its original divisor. Write $P_\lambda=\mathcal O_{\mathcal{E}}([-\lambda]-[0])$ as in \cite{KZrank}. In this convention the Picard coordinate of the root line changes by $-2(a-b)$. Taking $a-b=\gamma\mu/2$ on a chosen lift realizes the shift $\lambda\mapsto\lambda-\gamma\mu$ in nonzero weight $\mu$ at a transverse point. Weight zero uses the identity correspondence. The restriction of the transported connection to $F'$ acquires the divisor
$t_\gamma^*([b]-[a])-([b]-[a])$ relative to its initial divisor. Thus this particular correspondence naturally lives among meromorphic difference connections. Establishing an action on the eigenspace of a prescribed transfer matrix requires information about the transported difference lift.

\subsection{An elliptic exchange matrix from two bases of sections}
The coefficients of Felder's face matrix can already be seen in a single space of theta sections \cite{FVB,KZrank}. Fix lifts $z,w,\lambda,\gamma$ and put $v=z-w$. On the $x$-curve consider the degree-two line of Abel coordinate $z+w-\lambda-\gamma$. Two ordered bases on the regular locus are
\begin{align*}
 F_+(x)&=\theta(x-z+\gamma)\theta(x-w+\lambda),
 &F_-(x)&=\theta(x-w)\theta(x-z+\lambda+\gamma),\\
 G_+(x)&=\theta(x-z)\theta(x-w+\lambda+\gamma),
 &G_-(x)&=\theta(x-w+\gamma)\theta(x-z+\lambda).
\end{align*}
The sum of the two zeros is the same in every entry. Assuming
$\theta(\lambda)\theta(v-\gamma)\theta(v+\gamma)\ne0$ and distinct generic evaluation points, evaluation at the zeros $w$ of $F_-$ and $z-\gamma$ of $F_+$ determines the first row of the change of basis. For instance
$G_+(w)/F_+(w)=\theta(v)\theta(\lambda+\gamma)/[\theta(v-\gamma)\theta(\lambda)]$. The same two evaluations for $G_-$ give
\[
 \binom{G_+}{G_-}=
 \begin{pmatrix}\alpha(v,\lambda)&\beta(v,\lambda)\\
 \beta(v,-\lambda)&\alpha(v,-\lambda)\end{pmatrix}\binom{F_+}{F_-},
 \quad
 \begin{aligned}
 \alpha(v,\lambda)&=\frac{\theta(v)\theta(\lambda+\gamma)}
                          {\theta(v-\gamma)\theta(\lambda)},\\
 \beta(v,\lambda)&=-\frac{\theta(\gamma)\theta(v+\lambda)}
                          {\theta(v-\gamma)\theta(\lambda)} .
 \end{aligned}
\]
Here the spectral argument records the separation of the marks, whereas the other argument records the flat part of their line. With the unit on the two equal-weight lines this gives the fundamental face matrix in the chosen frame. It identifies an exchange on the incidence space. Identifying that exchange with convolution of two actual oper modifications entails matching the two possible intermediate lattices and their determinant polarizations.

\subsection{Resonance and the periodic two-site XYZ chain}
\label{sec:dual-ers-periodic-xyz}
In the split equation of \eqref{eq:diamond-ranktwo-ell} let $Q$ have degree $d$ with reduced, separated zero divisor, and suppose that the multiplier of the flat quotient $P/Q$ is $\omega^m$ with $\zeta^2q^m=1$. Put $z=e^{2\pi i v}$, $q=e^{2\pi i\gamma}$ and $P=z^mQh$. The equation for the complementary section reduces to
\[
 \alpha\bigl(h(v)-h(v+\gamma)\bigr)
 = z^{-m}\rho(z)/[Q(z)Q(qz)]=R(v),\qquad \alpha=\zeta^{-1}.
\]
At each root $u_j=e^{2\pi i t_j}$ the prescribed residue of $h$ is
$a_j=\zeta u_j^{-m-1}\rho(u_j)/(2\pi i Q'(u_j)Q(qu_j))$. Let $H(v)=\sum_j a_j\theta'(v-t_j)/\theta(v-t_j)$ and $S=2\pi i\sum_j a_j$. The Bethe equations match the poles of $R$ and $\alpha(H-H\circ t_\gamma)$, so their difference $C$ is constant. The increment of $H$ along $\tau$ is $-S$. A split elliptic solution exists precisely when $S=C=0$, and is then $h=H+c_0$. In the extension problem one can take $h=H-Cv/(\alpha\gamma)+c_0$. Its affine period increments are the off-diagonal transition data of an extension of the two flat summands. This explains why a regular Bethe root can give an oper on the extension chart while the fixed split reconstruction fails \cite{KZrank}.

For a physical example take the fundamental periodic eight-vertex transfer matrix on two sites $\xi_1,\xi_2$ with $R(0)$ equal to the permutation. Put $U=\xi_1+\xi_2$. At generic sites its four decorated one-root solutions in this normalization are
\[
 t_{ab}=(U+\gamma+a+b\tau)/2,\quad
 c_b=\pi i b,\quad \zeta_b=e^{\gamma c_b},\quad
 Q_{ab}(v)=\theta(t_{ab}-v),\quad a,b\in\{0,1\}.
\]
Indeed $t_{ab}-\xi_1-\gamma=-(t_{ab}-\xi_2)+a+b\tau$, and theta automorphy gives
$\prod_j\theta(t_{ab}-\xi_j-\gamma)/\theta(t_{ab}-\xi_j)=\zeta_b^2$. With
$D(v)=\prod_j\theta(v-\xi_j)/\theta(v-\xi_j-\gamma)$, the eigenvalue is
\[
 \epsilon_{ab}(v)=\zeta_b^{-1}\frac{Q_{ab}(v+\gamma)}{Q_{ab}(v)}
       +\zeta_b D(v)\frac{Q_{ab}(v-\gamma)}{Q_{ab}(v)} .
\]
The root identity removes the apparent pole at $t_{ab}$. To recognize the eigenlines, write the local $R$ as $\sum_\alpha r_\alpha\sigma^\alpha\otimes\sigma^\alpha$ in the Pauli basis, including the identity. The auxiliary trace gives a sum of the commuting matrices $\sigma^\alpha\otimes\sigma^\alpha$, so all four Bell vectors are eigenvectors. Matching the eigenvalues at the two sites by theta addition fixes the four meromorphic sections with the required multipliers \cite{KZrank}. In the order $(a,b)=(0,0),(1,0),(0,1),(1,1)$ the eigenlines are generated by
$|+-\rangle-|-+\rangle$, $|+-\rangle+|-+\rangle$, $|++\rangle-|--\rangle$, and $|++\rangle+|--\rangle$. Each has one auxiliary root. In particular the geometric degree condition $K=2d$ can be read off here even for a Bell vector supported on the two equal-spin states. Changing the physical boundary changes the automorphy problem, as the signed example below illustrates.
\subsection{The top matrix, level and rank-two model}
\label{sec:dual-ers-classical-level}
Take $d=1$ and the theta frame $s_a=\theta_\omega(p_a/z)$, where
$\theta_\omega(u)=\sum_n(-u)^n\omega^{n(n-1)/2}$ and nonzero constant
column factors are absorbed in the top normalization. For distinct $x_a$
write $V_{ba}=x_a^b$, $P=\operatorname{diag}(p_a)$,
$t=q^{-1}$ and
\[
 S=V^{-1}\operatorname{diag}_{0\le b<N}(t^b)V,\qquad
 \mathbb L_2(z)=\sum_{n\in\mathbb Z}(-z)^{-n}\omega^{n(n-1)/2} S^n P^n .
\]
Indeed the $n$th Fourier term in each column of the cyclic matrix is
$(-z)^{-n}\omega^{n(n-1)/2}(t^nx_a)^b p_a^n$.
Left division by $V$ gives the displayed matrix, with a fixed order
of the two factors in every term. In particular
\[
 D_N/\det V=\det\mathbb L_2(z),\qquad
 \mathbb L_2(\omega z)=-(\omega z)^{-1}S\mathbb L_2(z)P .
\]
The determinant is the coordinate-trigonometric KS classical current.
Its prescribed theta section $R(z)=\prod_a\theta_\omega(\mu_a/z)$
has the same characteristic exactly when
$\prod_a\mu_a=\det S\det P=q^{-N(N-1)/2}\prod_ap_a$.
After this equality, the $N-1$ normalized Fourier coefficients
specify the characteristic level on the nonzero constant-mode chart.
We compute these coefficients below.
The matrix is an explicit determinant presentation with spectral
parameter. Its whole ordinary characteristic polynomial at each
fixed $z$ is a different invariant question. On the regular marked chart the kernels at the determinant zeros
give the local symplectic transformation to ordinary elliptic
Ruijsenaars (Propositions~\ref{prop:oval-two-kernel-lax}
and~\ref{prop:oval2-wronskian-integrability}). Identifying physical
vertex eigenlines requires a choice of boundary and compatible
period data as in Section~\ref{sec:dual-ers-periodic-xyz}.

For two colors,
\[
 S=\frac1{x_1-x_0}
 \begin{pmatrix}x_1-tx_0&x_1-tx_1\\ tx_0-x_0&tx_1-x_0\end{pmatrix}.
\]
At $\omega\ne0$ the Abel recurrence determines the Fourier coefficients
from their two representatives. The
scalar Bethe and universal FV dressing from the rank-two oper
apply on the admissible marked chart. A constant physical boundary
matrix and a Floquet character have separately specified automorphies.

\subsection{Fourier Hamiltonians of the magnetic determinant}
For arbitrary $N$, take degree-one columns
$s_a(z)=\theta_\omega(p_a/z)$, $0\le a<N$, with distinct twists $x_a$,
and let $\Delta(x)=\prod_{a<b}(x_b-x_a)$. In this degree-one chart
the top minor gives the coordinate-trigonometric KS
current of Grekov and Zotov,
\begin{align}
 \mathcal O(z)&=D_N(z)/\Delta(x)=\sum_{n\in\mathbb Z}(-z)^{-n}\Omega_n,
 \nonumber\\
 \Omega_n&=\sum_{\sum n_a=n}\omega^{\sum_a n_a(n_a-1)/2}
   \frac{\Delta((x_a q^{-n_a})_a)}{\Delta(x)}\prod_a p_a^{n_a}.
 \label{eq:diamond-top-ell}
\end{align}
Expanding each column of $D_N$ gives a Vandermonde determinant in
$x_aq^{-n_a}$, which proves the formula. For a prescribed spectral
section $R(z)=\prod_b\theta_\omega(\mu_b/z)=\sum_n(-z)^{-n}r_n$,
the characteristic and the normalized level equations are
\begin{equation}
 M_*:=q^{-N(N-1)/2}\prod_a p_a=\prod_b\mu_b,
 \qquad \frac{\Omega_j}{\Omega_0}=\frac{r_j}{r_0}
 \quad (1\le j<N).
 \label{eq:diamond-abel-ell}
\end{equation}
On $\Omega_0r_0\ne0$ these conditions are equivalent to
proportionality of the two nonzero sections. Shifting every Fourier
index up by one gives $\Omega_{n+N}=M_*\omega^n\Omega_n$, with the
same recurrence for the $r_n$ after choosing the displayed
characteristic. Once the characteristics agree, a single scalar
identifies sections with the same normalized coefficients.

For $N=2$, fixing $p_0p_1/q=\mu_0\mu_1$ fixes the Abel product.
The remaining level equation is $\Omega_1/\Omega_0=r_1/r_0$.

To compare this oper determinant with the classical particle system,
choose lifts $q=e^{2\pi i h}$, $\omega=e^{2\pi i\widetilde\tau}$ and
$p_a=e^{2\pi i t_a}$. Use additive particle coordinates $Q_a=\log x_a$
and momenta $\pi_a=c\,t_a$ with $c\ne0$ and
$\{\pi_a,Q_b\}=\delta_{ab}$. Thus $\{t_a,\log x_b\}=\delta_{ab}/c$.
The following theorem is due to Zotov \cite[Theorem~2 and \S7.1]{ZotovKS2026}.
His proof uses interpolation with theta functions. We give a proof from
the adjacent minors of the oper flag.

\begin{theorem}\label{thm:zotov-oval2}
Fix $N\ge1$, $\operatorname{Im}\widetilde\tau>0$ and $h$. On the
$2N$-dimensional particle phase space the generating function satisfies
\[
 \left\{\frac{\mathcal O(z)}{\mathcal O(1)},
         \frac{\mathcal O(z')}{\mathcal O(1)}\right\}=0
\]
for fixed $z,z'\in\mathbb C^\times$ wherever the ratios are defined.
The normalized Fourier coefficients $H_r=\Omega_r/\Omega_0$, $1\le r\le N$, of
\eqref{eq:diamond-top-ell} are meromorphic, Poisson commute, and
are functionally independent on a dense open set. The last
Hamiltonian is the Abel product $H_N=M_*$.
\end{theorem}

\begin{proof}
Put $\lambda=e^{2\pi i u}=z^{-1}$ and $t=q^{-1}$. The multiplicative
matrix before taking its determinant has entries
\[
 x_a^k\,\theta_\omega(\lambda t^k p_a),\qquad 0\le k<N .
\]
Dividing its determinant by $\Delta(x)$ gives the expansion in
\cite[(2.22)--(2.24), (C.23)--(C.25)]{ZotovKS2026}.
Since $(-z)^{-r}=(-\lambda)^r$, its coefficients are exactly
$I_r^{\rm trig}=\Omega_r$. In the odd Jacobi theta frame the matrix
and its determinant are
\[
 B_{ka}(u)=x_a^k\,\vartheta(u+t_a-kh\mid\widetilde\tau),
 \qquad D(u)=\det B(u).
\]
At $z=e^{2\pi i v}$ we have $u=-v$, so oddness gives
$B_{ka}(-v)=-x_a^k\vartheta(v+kh-t_a\mid\widetilde\tau)$,
the negative of the additive oper entry.
Using $\vartheta(y\mid\widetilde\tau)
=i\omega^{1/8}e^{-\pi i y}\theta_\omega(e^{2\pi i y})$ gives
\[
 \frac{\mathcal O(e^{-2\pi i u})}{\mathcal O(1)}
     = e^{\pi iNu}\frac{D(u)}{D(0)} .
\]
Write $D_N(v)=(-1)^N D(-v)$ in the additive oper frame, and let
$z_1,\ldots,z_N$ be its ordered simple zeros with compatible Abel lifts.
The rank reduction of the oper flag in
Proposition~\ref{prop:oval2-wronskian-integrability} gives
$\{z_i,z_j\}=0$ and independent $dz_i$. Since
\[
 \mathcal H(v):=\frac{D_N(v)}{D_N(0)}
       =\prod_{i=1}^N\frac{\vartheta(v-z_i)}{\vartheta(-z_i)},
\]
the functions $\mathcal H(v)$ at fixed $v$ Poisson commute. Under
$u=-v$ the exponential factor $e^{\pi iNu}$ in the multiplicative
normalization is independent of the particles. Thus the normalized
multiplicative current also Poisson commutes with itself, and extracting
Laurent coefficients gives involution of $\Omega_r/\mathcal O(1)$.
Dividing these coefficients by $\Omega_0/\mathcal O(1)$ gives the
claimed involution of the $H_r$.

For independence choose a regular reference phase point $m_0$ with
$D_N(0)\ne0$ and fix the numerical arguments $v_i=z_i(m_0)$.
Differentiating $D_N(z_i(m))=0$ with respect to the particle data $m$
gives
\[
 d_m\mathcal H(v_i)\big|_{m_0}
   =-\frac{D_N'(v_i)}{D_N(0)}\,dz_i\big|_{m_0}.
\]
The $N$ evaluations have independent differentials. By the recursion
$\Omega_{n+N}=M_*\omega^n\Omega_n$, with $H_0=1$ and
$H_N=M_*$, every $\Omega_n/\Omega_0$ is a function of
$H_1,\ldots,H_N$. The convergent theta expansions then express the
normalized evaluations through these same $N$ functions on
$\mathcal O(1)\Omega_0\ne0$. Their differential rank is therefore $N$.

The bracket identities extend meromorphically in the particle variables
and the step $h$. To check the generic rank also at a fixed exceptional
step, take $x_a=R^{a-1}$ in the Wronskian with additive step. After division by
$R^{\sum_{j=0}^{N-1}j^2}$, the unique leading permutation gives
\[
 D_N(v)/R^{\sum j^2}\ \longrightarrow\
       \prod_{a=1}^N\vartheta(v+(a-1)h-t_a)
       \qquad(R\to+\infty).
\]
The expansion converges with its first particle derivatives in $t_a$.
Choose the $t_a$ so the limiting roots are simple, distinct and away
from zero. Their Jacobian with respect to the $t_a$ tends to the
identity. The zeroth Fourier coefficient is generically nonzero as
well. In the multiplicative frame the limiting theta product has
constant multivariate coefficient one in its momentum characters.
For large finite $R$ the evaluation and recurrence arguments therefore
give rank $N$ at this fixed step, as in \cite[\S7.1]{ZotovKS2026}.
\end{proof}

On the regular reduction at fixed $M_*$ by simultaneous rescaling of the
$x_a$, the independent Hamiltonians are $H_1,\ldots,H_{N-1}$. Indeed,
$c\log M_* /(2\pi i)$ generates simultaneous translation of the $Q_a$.
Every $H_r$ is invariant under this translation since the two
Vandermondes in \eqref{eq:diamond-top-ell} have equal degree.
Independence of $dH_1,\ldots,dH_{N-1},dM_*$ gives the asserted count
on the regular reduced space of dimension $2N-2$.

The twists $x_a$ of the oper are the positions in the magnetic current.
Fixing these positions cuts the Liouville level by the fixed-position
slice. The comparison above also identifies the lines used on the two
sides. At a simple zero $v_i$ the right null line of $B(-v_i)$ is the
kernel of the oper matrix at $v_i$, since the matrices differ by the
scalar $-1$. Zotov uses these null lines in his interpolation proof
\cite[\S6.3]{ZotovKS2026}. In the electric construction below they
supply the coefficients of a difference connection.

\subsection{The electric Ruijsenaars matrix from the site kernels}
\label{sec:dual2-electric}
The kernels at the $N$ marked sites also yield a matrix in the electric
coordinates. Use the odd additive theta frame. Choose $q=e^{2\pi i h}$,
$x_a=e^{h c_a}$ and $s_a(v)=\vartheta(v-t_a)$, absorbing any common
scalar change of twist used to pass from the multiplicative frame.
Let $z_i$ be distinct simple zeros of the top Wronskian, and choose
lifts with $\sum_i z_i=\sum_a t_a-hN(N-1)/2$. At $z_i$ take a nonzero
right null vector $b_i$ for
$[x_a^j\vartheta(z_i+jh-t_a)]_{0\le j,a<N}$. Define
\[
 M_{ia}(u)=b_{ia}e^{c_au}\vartheta(z_i+u-t_a),\qquad
 B(u)=M(u+h)M(u)^{-1},\qquad w=u-(N-1)h .
\]
\begin{proposition}\label{prop:oval-two-kernel-lax}
Assume $0,h,\ldots,Nh$ are distinct on $\mathcal{E}$, $\det M$ is nonzero at
one regular point and $h+z_i-z_j\notin\mathbb Z+\tau\mathbb Z$.
On the chart where the diagonal entries of the residue below are
nonzero, a constant diagonal gauge yields
\begin{equation}
 B_{ij}(u)=r_j\,\Phi(z_i-z_j+h,w),\qquad
 \Phi(v,w)=\frac{\vartheta'(0)\vartheta(w+v)}
                   {\vartheta(w)\vartheta(v)} .
 \label{eq:mon-dual2-electric}
\end{equation}
In particular this is the ordinary eRS matrix at coupling $-h$ in
the convention of oval~3, with electric momenta $Y_j$ given by
\[
 r_j=\frac{\vartheta(h)}{\vartheta'(0)}Y_j
      \prod_{l\ne j}\frac{\vartheta(z_j-z_l-h)}{\vartheta(z_j-z_l)} .
\]
\end{proposition}
\begin{proof}
Let $e=(1,\ldots,1)^{\mathsf T}\in\mathbb C^N$. The kernel equations give
$M(jh)e=0$ for $j=0,\ldots,N-1$. The determinant, after
stripping $e^{u\sum c_a}$, is a theta section of degree $N$.
The assumed nonzero section therefore has exactly these simple zeros,
and its multipliers and the chosen Abel lifts give
\[
 \det M(u)=C e^{u\sum c_a}\prod_{j=0}^{N-1}\vartheta(u-jh).
\]
For arbitrary lifts let
$\sum_a t_a-\sum_i z_i-hN(N-1)/2=m+n\tau$ with $m,n\in\mathbb Z$.
The ratio of the two sides before fixing $C$ has periods
$(1,e^{2\pi in\tau})$ and no divisor, so it equals
$C e^{2\pi inu}$ when the right side has unit constant.
Consequently an arbitrary lift multiplies $\det B$ below by
$e^{2\pi i n h}$. Translating a lift of one $z_i$ by the corresponding
lattice element gives the stated compatible frame.

The possible poles of $B$ are simple. At $jh$ the residue of $M^{-1}$
has image $\mathbb C e$. Multiplying by $M((j+1)h)$ removes it
for $j<N-1$. At the last point $M(Nh)$ is invertible and the residue
$R$ has rank one. The exact period laws are
\[
 B(u+1)=B(u),\qquad B(u+\tau)=e^{-2\pi ih}G B(u)G^{-1},
 \qquad G=\operatorname{diag}(e^{-2\pi i z_i}).
\]
Each entry is the unique meromorphic section of its indicated
nontrivial flat line with that residue and allowed pole. It equals
$R_{ij}\Phi(z_i-z_j+h,w)$. If $R=\alpha\beta^{\mathsf T}$,
conjugation by $\operatorname{diag}(\alpha_i^{-1})$ changes its entries
to $r_j=\alpha_j\beta_j=R_{jj}$. This proves
\eqref{eq:mon-dual2-electric}. It also fixes the central integral
directly:
\[
 \det B(u)=\Bigl(\prod_a x_a\Bigr)
      \frac{\vartheta(w+Nh)}{\vartheta(w)},\qquad
 \prod_jY_j=\prod_a x_a .
\]
\end{proof}
The raw $B$ is in the eRS gauge. The fundamental solution with the prescribed characters is $M/\vartheta(u)$, whose transfer matrix is $\vartheta(u)B(u)/\vartheta(u+h)$. The period characters are fixed throughout the construction. The cofactor residues below determine the symplectic form of this map. Proposition~\ref{prop:mirror-ers-electric-levels} computes the pullbacks of its electric Hamiltonians. At $N=2$ the two simple determinant
zeros of $M$ are $0,h$ and the only pole of $B$ is at $h$. Its trace is
$(r_1+r_2)\Phi(h,w)$ and its determinant is
$x_0x_1\vartheta(w+2h)/\vartheta(w)$; the cancellation at $u=0$ is
already essential in this case.
\par\smallskip\noindent\textbf{Flat characteristics on the classical slice.}
In this degree-one frame the characteristic of $s_a=\theta_\omega(p_a/z)$ is $\gamma_a=-p_a/\omega$. Fixing all lifted $\gamma_a$ in the inverse theorem thus fixes the $p_a$. For the classical level at fixed $x_a$, vary these characteristics with the Abel product prescribed and apply the inverse on each such fiber.

\subsection{Wronskian divisors and the particle symplectic form}
\label{sec:dual2-exact-symplectic}
Fix the step $h$ and the elliptic curve. In the odd theta frame the
unnormalized principal Wronskians of the first $k$ colors are
\[
 D_k(v)=\det_{\substack{0\le j<k\\1\le a\le k}}
          [x_a^j\vartheta(v+jh-t_a)],\qquad D_0=1 .
\]
Their divisors $Z_k$ have degree $k$. Write $z_i$ for the ordered zeros
of $D_k$, $y_j$ for those of $D_{k-1}$, and use lifts satisfying
$\sum_i z_i-\sum_j y_j=t_k-(k-1)h$. In these lifts
$D_k(v)=C_k\prod_i\vartheta(v-z_i)$. The lower divisors measure the
relative position of the two flags, and $Z_N$ records the oper sites.
Define
\[
 f(s)=\frac{\vartheta(s)}{\vartheta(s+h)},\qquad
 g(s)=\frac{\vartheta(s+h)}{\vartheta(s-h)},\qquad
 Y_i^{(k)}=x_k\prod_j f(z_i-y_j)\prod_{l\ne i}g(z_i-z_l).
\]
These quantities use only the twists and two successive divisors.
At rank one $z_1=t_1$ and $Y_1^{(1)}=x_1$.

\begin{proposition}\label{prop:oval2-wronskian-integrability}
On the chart of ordered simple roots where the neighboring divisor
ratios and their shifts above are finite and nonzero,
\begin{equation}
 \sum_{i=1}^N d\log Y_i^{(N)}\wedge dz_i
       =\sum_{a=1}^N d\log x_a\wedge dt_a .
 \label{eq:dual2-exact-symplectic}
\end{equation}
The map taking particle data to the top divisor has Lagrangian
fibers on this chart and its $N$ ordered roots are independent
Poisson-commuting functions.
\end{proposition}
\begin{proof}
There is a second expression at the previous level. At a root $y$ of
$D_{k-1}$, the adjacent-minor relation \eqref{eq:mon-dual-bethe}
in the additive variable gives
\[
 \frac{D_k(y)D_{k-2}(y+h)}{D_k(y-h)D_{k-2}(y)}
 =-\frac{x_{k-1}}{x_k}\frac{D_{k-1}(y+h)}{D_{k-1}(y-h)} .
\]
The removed same root contributes $\vartheta(h)/\vartheta(-h)=-1$.
Applying the momentum formula at rank $k-1$ and using the oddness of
$\vartheta$ consequently gives
\[
 Y_j^{(k-1)}=x_k\frac{D_k(y_j)}{D_k(y_j-h)}
            =x_k\prod_i f(z_i-y_j).
\]
This identity includes $k=2$, with $Y_1^{(1)}=x_1$.

Choose local logarithms, and put
$\lambda_k=\sum_i\log Y_i^{(k)}\,dz_i$.
Since $g(-s)=1/g(s)$, the preceding two formulas give, up to
closed constant-coefficient one-forms from the logarithm choices,
\begin{align*}
 \lambda_k-\lambda_{k-1}-\log x_k\,dt_k
 &=\sum_{i,j}\log f(z_i-y_j)\,d(z_i-y_j)\\
 &\quad+\sum_{i<l}\log g(z_i-z_l)\,d(z_i-z_l).
\end{align*}
Here $\sum_i z_i-\sum_j y_j=t_k-(k-1)h$ is the lifted Abel equality.
Each term on the right is closed on the fixed-$h$ slice. At rank one
$z_1=t_1$ and $Y_1^{(1)}=x_1$. Exterior differentiation and induction
give \eqref{eq:dual2-exact-symplectic}. Since its right side is
nondegenerate, the $2N$ functions $(z_i,\log Y_i^{(N)})$ are local
coordinates. The left side gives their canonical two-form, up to
the fixed scalar of the particle bracket. In particular the fibers
with the $z_i$ fixed are Lagrangian, including the Abel coordinate
before central reduction.
\end{proof}

With the position written first in both symplectic forms, put
$\Omega_{\rm mag}=\sum_a dQ_a\wedge d\pi_a$ and
$\Omega_{\rm el}=\sum_i dz_i\wedge d\log Y_i^{(N)}$.
Then \eqref{eq:dual2-exact-symplectic} gives
$\Phi^*\Omega_{\rm el}=-\Omega_{\rm mag}/c$ for
$Q_a=\log x_a$ and $\pi_a=c\,t_a$. Thus $c=-1$ makes the local
Wronskian map symplectic. Section~\ref{sec:mirror-ers-electric-levels}
computes the electric levels in these magnetic coordinates.

For $h$ outside the period lattice this chart is nonempty. Induct on
$k$ and choose $t_k$ so that the additional point $t_k-(k-1)h$ is
distinct from the previous roots and their translates by $\pm h$.
As a polynomial in $x_k$, $D_k(v)$ has leading coefficient
$D_{k-1}(v)\vartheta(v+(k-1)h-t_k)$ and constant coefficient
$\pm(\prod_{a<k}x_a)D_{k-1}(v+h)\vartheta(v-t_k)$.
For large $x_k$ the $k$ roots are simple and remain mutually separated
by $h$. At each old root $y$ the constant coefficient is generically
nonzero, and at $y-h$ the leading one is generically nonzero. Avoiding
finitely many values of $x_k$ thus gives the required neighboring
divisor ratios at finite $x_k$. This construction also allows the
twists to remain distinct.

\par\smallskip\noindent\textbf{Computing the residue at one time slice.}
We identify the conjugate variables just constructed with the electric
momenta wherever the site-kernel matrix is regular. Write $z_i$ for the $k$ zeros of
$D_k$ and $y_j$ for the $k-1$ zeros of $D_{k-1}$. Set $m=k-1$
and $A_{ja}(v)=x_a^j\vartheta(v+jh-t_a)$, $0\le j\le m$,
$1\le a\le k$. Denote by $b_a(v)$ the signed cofactor of the
last-row entry in column $a$. Choose the kernel row $b_{ia}=b_a(z_i)$.
Consider the $k$ functions
\[
 f_a(v)=\frac{b_a(v) A_{ma}(v)}{D_k(v)} .
\]
Each numerator is a last-row summand in the determinant expansion,
and has exactly the same period multipliers as its denominator.
These elliptic functions have simple poles only at the $z_i$. The sum
of their residues is zero for each $a$. Equivalently the row
$\ell_i=1/D_k'(z_i)$ satisfies $\ell^{\mathsf T}M(mh)=0$.

Differentiate just the last row of $A$ with respect to $v$ and denote
the resulting determinant divided by $D_k$ by $F(v)$. Then
$F(v+1)=F(v)$ and $F(v+\tau)=F(v)-2\pi i$. This follows by
differentiating the common theta multiplier of the last row.
The boundary integral on a positively oriented period parallelogram
therefore gives $\sum_i\operatorname{res}_{z_i}F=1$. In the derivative
of $M$ the exponential in each column contributes $c_a$ times the old
column, already annihilated by $\ell^{\mathsf T}$. With
$e=(1,\ldots,1)^{\mathsf T}\in\mathbb C^k$ we obtain
\[
 \ell^{\mathsf T}M'(mh)e=1,
 \qquad \operatorname*{Res}_{u=mh}M(u)^{-1}
             =e\ell^{\mathsf T}.
\]
The second equality is the inverse-matrix formula at a simple determinant
zero with prescribed right and left null vectors. In particular the
diagonal residue of $M(u+h)M(u)^{-1}$ is
$r_i=(M(kh)e)_i/D_k'(z_i)$.

The cofactor rows formed from rows $0,\ldots,k-2$ and $1,\ldots,k-1$
at $z_i$ span the same right kernel, since all $k$ rows there have
rank $k-1$. Their respective final coordinates are $D_{k-1}(z_i)$
and $(\prod_{a<k}x_a)D_{k-1}(z_i+h)$. The determinant of rows
$1,\ldots,k$ is $(\prod_{a\le k}x_a)D_k(z_i+h)$. Expansion along
its final row now gives
\begin{equation}
 r_i=x_k\frac{D_k(z_i+h)}{D_k'(z_i)}
             \frac{D_{k-1}(z_i)}{D_{k-1}(z_i+h)} .
 \label{eq:dual2-cofactor-momentum}
\end{equation}
All factors arise from the raw Wronskians. A diagonal conjugation of
the electric matrix leaves its diagonal residues unchanged.

In the odd theta product frame the formula for $r_i$ contains
$D_k(z_i+h)/D_k'(z_i)$ and
$\prod_j f(z_i-y_j)=D_{k-1}(z_i)/D_{k-1}(z_i+h)$.
Dividing by the diagonal residue prefactor in \eqref{eq:mon-dual2-electric}
therefore recovers exactly $Y_i^{(k)}$. Thus the kernel construction
realizes the same conjugate coordinates wherever it is regular.
These residues give every coefficient of the electric characteristic
polynomial by Proposition~\ref{prop:mirror-ers-electric-levels}.

\input{sections/dual-rs-gluing}

\subsubsection{A weak-step check with the multiplicative twists fixed}
\label{sec:dual2-weak-step}
Let the $x_i$ be distinct and nonzero, and let the $t_i$ be distinct
on the elliptic curve. As $h\to0$ keep the $x_i$ fixed. This scaling
provides a direct check of \eqref{eq:dual2-exact-symplectic} in ordinary
particle coordinates. Write $l_i=\log x_i$, choose the ordering
$z_i(0)=t_i$, and set
\[
 \alpha_i=\partial_{l_i}\log\Delta(x)
        =x_i\sum_{j\ne i}(x_i-x_j)^{-1},\qquad
 \beta_i=\partial_{t_i}\log\prod_{a<b}\vartheta(t_a-t_b)
        =\sum_{j\ne i}\frac{\vartheta'(t_i-t_j)}{\vartheta(t_i-t_j)} .
\]
The first variations on a local regular chart are
\[
 z_i=t_i-h\alpha_i+O(h^2),\qquad
 \log Y_i=l_i+h\beta_i+O(h^2).
\]
Indeed the zero-step matrix has entries $x_a^j\vartheta(v-t_a)$ and
the column correction is $hjx_a^j\vartheta'(v-t_a)$.
Column replacement in the determinant gives
\[
 D_N(v)=\Delta(x)\prod_i\vartheta(v-t_i)
 \left[1+h\sum_i\alpha_i
       \frac{\vartheta'(v-t_i)}{\vartheta(v-t_i)}\right]+O(h^2).
\]
Interpret the displayed coefficients by holomorphic continuation at
their written denominators. Each zero is simple, so implicit
differentiation gives the asserted variation of $z_i$. At that zero
the kernel tends to the $i$th coordinate line. Normalize $b_{ii}=1$;
then the kernel rows are holomorphic in $h$. Write
$M_h(u)=H_h(u)\operatorname{diag}(e^{ul_a/h})$. The apparent
singular dependence of this column factor cancels exactly:
\[
 B_h(u)=H_h(u+h)\operatorname{diag}(x_a)H_h(u)^{-1},\qquad
 H_0(u)=\vartheta(u)I .
\]
Its diagonal at a regular $u$ is
$x_i[1+h\vartheta'(u)/\vartheta(u)]+O(h^2)$, since the other
first-order correction is a commutator with a diagonal matrix and
has zero diagonal. In the eRS expression the diagonal kinematic
factor is $1+h[\vartheta'(u)/\vartheta(u)-\beta_i]+O(h^2)$.
This yields the claimed momentum variation. Both correction vectors
are gradients in their respective independent variables, so already
at this order
\[
 \sum_i d\log Y_i\wedge dz_i=\sum_i dl_i\wedge dt_i+O(h^2)
\]
as a two-form on each fixed-$h$ slice. Joint holomorphic dependence
in the particle variables makes this remainder coefficientwise.
The calculation works for every truncation. For $i<k$ the drift
difference of the overlapping root in ranks $k,k-1$ is
$\alpha_i^{(k)}-\alpha_i^{(k-1)}=x_i/(x_i-x_k)$.
For generic twists this avoids $0,1,-1$. Thus small nonzero steps
and generic distinct $t_i$ provide a nonempty simultaneous regular
chart for the pole and rank reductions above.

\subsection{The two-particle generating function}
\label{sec:mon-mirror-symplectic}
Use the compatible lifts and the eRS momentum normalization of
\eqref{eq:mon-dual2-electric}. Suppress the two centers and choose the following coordinates.
\begin{align*}
 (t_1,t_2)&=(T,-T), & (x_1,x_2)&=(e^k,e^{-k}),\\
 (z_1,z_2)&=(s-h/2,-s-h/2), & (Y_1,Y_2)&=(e^l,e^{-l}).
\end{align*}
The last parametrization follows from $Y_1Y_2=x_1x_2=1$.
Everything below is local on the simple, noncolliding chart. Choose
consistent logarithms and write
$f(v)=\log[\vartheta(v+h/2)/\vartheta(v-h/2)]$.
The two momentum equations, up to additive logarithmic constants, are
\begin{align}
 2k&= f(s+T)-f(s-T),\label{eq:mon-rank2-k}\\
 2l&=2\log\frac{\vartheta(2s+h)}{\vartheta(2s-h)}
                 -f(s+T)-f(s-T).\label{eq:mon-rank2-l}
\end{align}
Here and below the two indices start at one for the particle pair.
Indeed, in these coordinates the top section is
\[
 D(v)=e^{-k}\vartheta(v-T)\vartheta(v+h+T)
       -e^k\vartheta(v+T)\vartheta(v+h-T)
   = C\vartheta(v-z_1)\vartheta(v-z_2).
\]
Evaluating at $z_1$ gives \eqref{eq:mon-rank2-k}. To compute the
electric momentum ratio choose the kernel row
$b_i=(1/\vartheta(z_i-T),-1/\vartheta(z_i+T))$. Every row
of $M(h)$ then has the form $(d_i,-d_i)$, by $D(z_i)=0$.
Set $e_i=\sum_a M_{ia}(2h)$. At $u=h$ the right kernel of $M$
is spanned by $(1,1)^{\mathsf T}$ and its left kernel by
$(d_2,-d_1)$. Since $\det M$ has a simple zero, the ratio of the
diagonal entries of $\operatorname{res}_{u=h}M(u+h)M(u)^{-1}$
is $r_1/r_2=-(e_1/d_1)/(e_2/d_2)$. Direct substitution gives
\[
 \frac{e_i}{d_i}
  =\frac{e^k\vartheta(z_i+2h-T)}{\vartheta(z_i+h-T)}
    -\frac{e^{-k}\vartheta(z_i+2h+T)}{\vartheta(z_i+h+T)}
  =-\frac{D(z_i+h)}
       {\vartheta(z_i+h-T)\vartheta(z_i+h+T)} .
\]
Using the product expression for $D$ and oddness of $\vartheta$,
the residue ratio becomes
\[
 \frac{r_1}{r_2}=
   \frac{\vartheta(2s+h)}{\vartheta(2s-h)}
         \exp[-f(s+T)-f(s-T)] .
\]
Passing from the $r_i$ to the $Y_i$ supplies a second factor
$\vartheta(2s+h)/\vartheta(2s-h)$ in $Y_1/Y_2$ and proves
\eqref{eq:mon-rank2-l}.

It follows that $\partial_T l=-\partial_s k$, so
\[
 \sum_i dz_i\wedge d\log Y_i=2ds\wedge dl
     =2dT\wedge dk=\sum_a dt_a\wedge d\log x_a .
\]
There is a local generating function. If $F'=f$ and
$G'(s)=\log[\vartheta(2s+h)/\vartheta(2s-h)]$, take
\[
 \mathcal S(s,T)=\tfrac12\{F(s+T)+F(s-T)\}-G(s).
\]
Its differential is $k\,dT-l\,ds$ after choosing the compatible
logarithmic branches and allowing linear terms. These formulas compare
the two sets of coordinates furnished by the electric site kernels.
They give a local symplectic identification in reduced rank two.
The next formula computes the electric trace in these coordinates.

\subsection{The ordinary eRS trace on the two-particle chart}
\label{sec:rank-two-mirror-trace}
Keep the source weights $x=(e^k,e^{-k})$ fixed and use the same electric
normalization. With $s$ determined by \eqref{eq:mon-rank2-k}, the first
ordinary eRS Hamiltonian at coupling $-h$ pulls back to
\begin{equation}
 H= e^{k-f(s+T)}\frac{\vartheta(2s+h)}{\vartheta(2s)}
     +e^{-k+f(s+T)}\frac{\vartheta(2s-h)}{\vartheta(2s)} .
 \label{eq:rank-two-mirror-trace}
\end{equation}
Indeed the trace is $Y_1\vartheta(2s-h)/\vartheta(2s)$ plus
$Y_1^{-1}\vartheta(2s+h)/\vartheta(2s)$. Eliminating $f(s-T)$ from
\eqref{eq:mon-rank2-k} and \eqref{eq:mon-rank2-l} gives
$Y_1=e^{k-f(s+T)}\vartheta(2s+h)/\vartheta(2s-h)$.

\begin{proposition}\label{prop:rank-two-mirror-trace}
Fix $T,k$ with $\vartheta(2T)\sinh k\ne0$. On the branch $s\to T$
as $h\to0$, the trace in \eqref{eq:rank-two-mirror-trace} is
\[
 H=2\cosh k-\frac{h^3}{4\sinh k}
       \left(\frac{\vartheta''}{\vartheta}\right)'(2T)+O(h^4).
\]
For the odd theta function of a smooth elliptic curve the cubic
coefficient is generically nonzero and depends on $T$.
\end{proposition}
\begin{proof}
Set $s=T+h\alpha$ and divide the cross-multiplied root equation by
$h\vartheta'(0)\vartheta(2T)$. At $h=0$ the equation is
$(\alpha-1/2)-e^{2k}(\alpha+1/2)=0$. Its derivative in $\alpha$
is nonzero, so the implicit function theorem gives
$s=T+ah+bh^2+O(h^3)$. Put $\rho=\vartheta'/\vartheta$. Expanding the same
equation to the next order gives
\[
 a=-\tfrac12\coth k,\qquad b=-(a^2-\tfrac14)\rho(2T).
\]
Divide the two summands of \eqref{eq:rank-two-mirror-trace} by $e^{\pm k}$
and expand their logarithms at $h=0$. They are
\begin{align*}
 h^2(\tfrac12\pm a)\rho'
 +h^3\big[\pm b\rho'+(a\pm\tfrac32a^2\pm\tfrac18)\rho''\big]+O(h^4),
\end{align*}
with $\rho$ and its derivatives evaluated at $2T$. The weighted sum
of the quadratic terms vanishes since $2a\sinh k+\cosh k=0$. The
cubic term is $-(2\rho\rho'+\rho'')/(4\sinh k)$. This is the claimed
derivative of $\vartheta''/\vartheta$. The latter quotient is
$1$-periodic and cannot be constant: under translation by $\tau$ it
changes by a nonconstant affine expression in $\rho$. Its derivative
is therefore nonconstant as well.
\end{proof}

The cubic term rules out $H=x_1+x_2$, and more generally dependence on
the source weights alone, for generic small $h$ in this chart. The
trigonometric and rational theta functions have constant
$\vartheta''/\vartheta$, so this obstruction disappears in those
specializations. The calculation holds with fixed $k$ away from
$\sinh k=0$ and is nonuniform in the differential scaling $k=O(h)$.
The ancillary calculation also evaluates the trace directly from the
kernel matrix and compares it with \eqref{eq:rank-two-mirror-trace}.
For general $N$, the magnetic divisor gives independent Hamiltonians
by Theorem~\ref{thm:zotov-oval2} and
Proposition~\ref{prop:oval2-wronskian-integrability}.
For the electric levels, Proposition~\ref{prop:mirror-ers-electric-levels}
expresses each coefficient as a residue in the magnetic variables. The
two-particle trace already shows why the resulting functions also depend
on the column zeros.

\subsection{The two-site comparison of ovals 2 and 3}
\label{sec:diamond-signed-bloch}
A boundary calculation supplies a test of the reflection which is invisible
in the characteristic polynomial. Consider the two-site eight-vertex chain
with $\sigma^z$ twist in the odd spin sector and use
$\theta_j(v)=\vartheta_j(\pi v\mid\tau)$.
Assume the four site endpoints $\xi_i,\xi_i+\gamma$ are distinct, the step
is non-torsion, and the theta denominators below are nonzero. Set
\[
 m=(\xi_1+\xi_2+\gamma)/2,\quad x=(\xi_1-\xi_2-\gamma)/2,\quad
 y=x+\gamma,\quad d(v)=\prod_i\theta_1(v-\xi_i),\quad a(v)=d(v-\gamma).
\]
Let $H$ and $-H$ denote the two unnormalized eigenvalues, and
$h=H(\xi_1)/a(\xi_1)$. The site identity gives
$h^2=\theta_1(y)\theta_2(y)/(\theta_1(x)\theta_2(x))$.
For $\kappa=h\theta_1(x)/\theta_2(y)$, the two Baxter sections are
\[
 Q_\pm(v)=\theta_1(v-m)\pm\kappa\theta_2(v-m),\qquad
 (a T_{\gamma}-d T_{-\gamma})Q_\pm=\pm H Q_\pm .
\]
Here $T_\gamma$ translates the argument by $\gamma$. The four endpoint
values fix the identity because the residuals, after separating the two
theta characters, have degree three and vanish at all four endpoints.
Both $Q_\pm$ acquire $-1$ under $v\mapsto v+1$. The unqualified
even-length pure-product rule used in the earlier rank-two spectral
comparison gives $+1$ on these branches. In the periodic frame
$P_\pm=e^{\pi i v}Q_\pm$ the forward and backward shifts acquire factors
$q^{-1/2}$ and $q^{1/2}$, respectively, where $q=e^{2\pi i\gamma}$.
With $D_{\rm cov}=q\,d/a$ their relative coefficient is $-1$.
The correction concerns the physical boundary and its translation lift.
The rank-two degree formula and the independent Picard variable used in
the dynamical Bethe equations apply with their original hypotheses.

\paragraph{Ordered Lax marks and the signed Lam\'e modes.}
Take particle coupling $g=\gamma$ and use the ordered site lifts
as eRS positions on $E_{2\tau}$. Put $r=\xi_1-\xi_2$ and take
$\eta=-\gamma$. In this subsection write
$\theta(s)=\theta_1(s\mid 2\tau)$ and set
\[
 a_\pm=\frac{\theta(r\mp\gamma)}{\theta(r)},\qquad
 K=\frac{\theta_4(0\mid 2\tau)}{\theta_4(\gamma\mid 2\tau)},\qquad
 H_1=a_+Y_1+a_-Y_2,\quad H_2=Y_1Y_2 .
\]
These are the coefficients of the two-particle characteristic
equation in Section~\ref{sec:oval3}. If $z_{\rm R}$ is the additive
Lax coordinate, the $21$ entry vanishes at $z_{\rm R}=r-\gamma$
and the $12$ entry at $z_{\rm R}=-r-\gamma$. On the respective
coordinate lines the diagonal theta factor cancels $a_+$ or $a_-$,
giving the ordered marked eigenvalues $Y_1,Y_2$. Thus the cover with
its marks can be written in terms of $u=z_{\rm R}+\gamma$ and
$\rho=\lambda/K$. Put $t_0=H_1/K$ and $\delta_0=H_2/K^2$. The
characteristic equation becomes
\begin{equation}
 \rho\,\theta(u-\gamma)+\delta_0\rho^{-1}\theta(u+\gamma)
   =t_0\theta(u).
 \label{eq:oval23-marked-character}
\end{equation}
The two marks of each ordered solution are $(r,Y_1/K)$ and
$(-r,Y_2/K)$. The branch information is in the marked eigenvalue.

On $H_1=0,H_2=-K^2$, the characteristic equation is the one-gap
difference Lam\'e dispersion relation. Fix a local logarithm
$c=-\log(\rho)/\gamma$. The degree-one Bloch section
$\phi(s)=e^{-cs}\theta(s-u)$ has factors
\[
 \frac{\phi(s+1)}{\phi(s)}=-e^{-c},\qquad
 \frac{\phi(s+2\tau)}{\phi(s)}
    =-e^{-2\tau c+2\pi i(u-s-\tau)} .
\]
At the first mark the two signs use the same $u=r$ and one can
choose $c_-=c_++\pi i/\gamma$. The logarithm is an additional
local lift of the shift character $e^{-\gamma c}$.

Set $A(s)=\theta(s-\gamma)/\theta(s)$,
$B(s)=\theta(s+\gamma)/\theta(s)$, and
\[
 D=A(s)T_\gamma+B(s)T_{-\gamma},\qquad
 S(u)=\frac{\theta(2\gamma)\theta(u)}
            {\theta(\gamma)\theta(u+\gamma)} .
\]
The collision residue in $D\phi$ vanishes by
\eqref{eq:oval23-marked-character}. The shifts preserve the
degree-one automorphy and evaluation at $s=-\gamma$ gives
$D\phi=S(u)\rho\,\phi$
\cite[Theorem~11]{FVB}. The two eigenvalues of $D/S(r)$ at $u=r$
are $\pm h$. Indeed Jacobi duplication gives $h^2=a_-/a_+$,
and the second ordered value on the branch with first value $h$
is $-1/h$. In the regular $R(0)=P$ gauge these are the two
normalized XYZ site values on the same odd eigenline
\cite[Proposition~2.1]{NT}. The inverse gives the ordered
momenta $(Kh,-K/h)$ on that branch.

For $2|\operatorname{Im}\gamma|<2\operatorname{Im}\tau$, the
two-channel contour map of \cite{Signed} uses a horizontal cycle in
the pole-free strip. When its normalization period is nonzero, $U$
sends the two marked Bloch generators to $Q_+,Q_-$ and satisfies
\[
 (aT_\gamma-dT_{-\gamma})U=(H/h)\,U\,D/S(r).
\]
The two signed weights have a ratio that acquires $-1$ under
$s\mapsto s+\gamma$. On a finite unramified torus cover, a meromorphic
function with this law would have an invariant finite divisor.
Non-torsion forces the divisor to be empty and the function to be
constant. The separate Bloch lifts retain the sign.

For the nodal check set $\mu_i=e^{2\pi i\xi_i}$. The first normalized
accessory on either branch tends to a value $h^\circ$ with
$(h^\circ)^2=(q\mu_1-\mu_2)/(\mu_1-q\mu_2)$. The first Baxter
site equation gives the finite zero
$p=\mu_1(1-C)/(q^{-1}-C)$ with $C=q^{-1/2}h^\circ$.
The two signs give the two roots of
\[
 (1+q^{-1})p^2-2(\mu_1+\mu_2)p+(1+q)\mu_1\mu_2=0 .
\]
Their product is $q\mu_1\mu_2$. The symmetrized shifted Wronskian
of the two factors $1-p/z$ is
$(1-\mu_1/z)(1-\mu_2/z)$ in the balanced XXZ normalization.

\paragraph{The marked oper at nonzero trace.}
Keep the same positions and step, with $H_1H_2\ne0$ and the
discriminant nonzero at the marks. Retain the Bloch section from the
ordered point and put $Z(s)=\theta'(s)/\theta(s)$. Define
\begin{align}
 V_u(s)&=\frac{t_0\theta(\gamma)}{\theta'(0)}
           \bigl(Z(s)-Z(s-u)\bigr),\notag\\
 \mathcal D_u&=A(s)T_\gamma-\delta_0B(s)T_{-\gamma}+V_u(s).
 \label{eq:oval23-deformed-lame}
\end{align}
At the collision the two shifts contribute the residue
$\theta(\gamma)\bigl(\rho\theta(u-\gamma)+
\delta_0\rho^{-1}\theta(u+\gamma)\bigr)/\theta'(0)$ on $\phi$.
The potential cancels it by \eqref{eq:oval23-marked-character},
and its second pole is canceled by the zero of $\phi$ at $u$.
Thus $\mathcal D_u\phi$ belongs to the same one-dimensional theta
space. Evaluation at $s=-\gamma$ gives
\[
 \mathcal D_u\phi=E\phi,\qquad E=V_u(-\gamma)+S(u)\rho .
\]
The fixed mark $u=r$ gives a common operator for both ordered first
marks. Shifting the equation by $\gamma$ makes it a monic order-two
oper on the regular cyclic chart. In the frame $\phi/\theta(s-u)$
the preserved marked line has right Miura factor $T_\gamma-\rho$.

The same ordered points also give a two-column oper on the smooth
nonzero-trace spectral curve by the construction of
Section~\ref{sec:amsreader-evaluation}. Let $\mathcal M$ be the
spectral line, $P_\infty$ the pole sheet, and $P_i$ the two triangular
points of one ordered solution. Use the reference line
$\mathcal M_0=\mathcal M(P_1+P_2-2P_\infty)$. Its twists by
pullback from $E_{2\tau}$ avoid the theta divisor for generic $s$:
the image of the pullback is an elliptic curve and the genus-two
theta divisor is an irreducible curve of genus two. The positive
modifications in the split direct image are at $z_i=\pi(P_i)$
along the right coordinate lines. After the evaluation twist by
$[s]-[0]$, use the basis
$\theta(z-s+\xi_{3-i}+\gamma)/\theta(z-z_i)$.
The negative modification removes the value and first jet
along the left pole-sheet covector. To form the normalized
one-pole section impose zero value and set the first jet to one.
Cramer's rule gives the evaluated functions
$f_i(s)\propto\theta(s-\xi_i)\theta(s-\xi_i-\gamma)/D_0(s)$,
where $D_0(s)$ is the common two-jet determinant in this
normalization. The factors in the numerator are the residue of
the basis section at $z_i$ and the value of the complementary
basis section at $z=0$. For rows
$R_j=(Y_i^jf_i(s+j\gamma))_{i=1,2}$, put
$W_{ij}=\det(R_i,R_j)$ and $W=W_{01}$. The scalar oper is
\[
 T_\gamma^2-\frac{W_{02}}{W}T_\gamma
                  +H_2\frac{W(s+\gamma)}{W(s)} .
\]
It annihilates the two locally lifted sections
$e^{s\log(Y_i)/\gamma}f_i(s)$ by the row relation. Its top
Wronskian is proportional to
$\theta(s-\xi_1)\theta(s-\xi_2)/D_0(s)$ by the evaluation lemma.

\paragraph{Constant XYZ boundaries.}
For the ordinary single-row spin-$\tfrac12$ eight-vertex transfer,
the constant RTT twists are scalar multiples of
$I,\sigma^x,\sigma^y,\sigma^z$. The generic $R$ has simple Bell
spectrum, so the RTT condition forces $G\otimes G$ to preserve
each Bell line and hence commute with each global Pauli parity.
The normalized site matrices are $G_1R(r)$ and $R(-r)G_2$.
Their product is $G\otimes G$ by unitarity
\cite[\S2.1 and Proposition~2.1]{NT}. Since both ordered eRS
solutions have site product $\delta_0$, a Pauli twist puts them in
the same two-dimensional product block. Conjugation by an
orthogonal global Pauli negates the first site operator there.
Its two eigenvalues sum to zero, whereas the eRS sum is
$H_1/(Ka_+)$.

For $G=\nu_{\rm b} I$, the first-site eigenvalues divided by
$\nu_{\rm b}$ are the Bell values $b\pm c_R$ and $a_R\pm d_R$.
The theta identity for the odd pair is
$b^2-c_R^2=a_-/a_+$ with $b=(Ka_+)^{-1}$. The even product
$\theta_4(r+\gamma\mid2\tau)/\theta_4(r-\gamma\mid2\tau)$
has different zero and pole divisors in $r$.
The product of the two candidate first-site values divided
by the within-line site product must equal $a_-/a_+$. This
excludes the even pair generically. Equality for a mixed
pair would identify two distinct Bell eigenvalues. Thus only
the odd periodic pair fits at generic fixed lifts, on the level
\begin{equation}
 H_1=2\nu_{\rm b},\qquad H_2=\nu_{\rm b}^2K^2 .
 \label{eq:oval23-periodic-level}
\end{equation}
In these conditions the two branch points coalesce. The
discriminant numerator in $u$ is
$4\nu_{\rm b}^2 \theta(\gamma)^2
  \theta_4(u\mid2\tau)^2/\theta_4(\gamma\mid2\tau)^2$.
The normalization of the nodal curve is a connected
unramified double cover of $E_{2\tau}$. The local square-root
choices for the eigenvalue exchange under $u\mapsto u+1$,
since $\theta_4(u\mid2\tau)$ is periodic and the denominator
$\theta(u-\gamma)$ is antiperiodic.

The two periodic Baxter sections are
$Q_j^{\rm per}(v)=\theta_1(m+j/2-v\mid\tau)$, $j=0,1$.
The associated normalized transfer values are
\[
 \epsilon_j(v)=\nu_{\rm b}\,
 \frac{a(v)Q_j^{\rm per}(v+\gamma)+d(v)Q_j^{\rm per}(v-\gamma)}
      {a(v)Q_j^{\rm per}(v)} .
\]
The numerator vanishes at the sole zero of $Q_j^{\rm per}$ by
reflection about $m+j/2$. At the first site the ratios
are $\nu_{\rm b}(b-c_R),\nu_{\rm b}(b+c_R)$ and the second
site values are fixed by their product $\nu_{\rm b}^2$.
These data recover the full eigenvalue. The normalized
periodic transfer and the candidates have factors
$(1,q^{-1})$, simple poles allowed at $\xi_i+\gamma$,
and the same values at $\xi_i$. Their difference could only
have divisor class $[-2\gamma]-[0]$, incompatible with its
flat line $[-\gamma]-[0]$ for a non-torsion step.

For a monic equation $T_\gamma^2+\alpha(s)T_\gamma+\beta(s)$,
the function $\beta(s)/(\alpha(s)\alpha(s-\gamma))$ is
invariant under scalar meromorphic gauge. For the marked equation
from \eqref{eq:oval23-deformed-lame} it is
\[
 \frac{-\delta_0 A(s)B(s+\gamma)}
 {(E-V_u(s))(E-V_u(s+\gamma))}.
\]
At nonzero trace this has a simple zero at $s=u$, because
$E-V_u(u+\gamma)=S(u)\rho\ne0$. Its possible zeros are
$u,u-\gamma,\gamma,-2\gamma$ modulo the doubled lattice.
In particular it is generically nonzero at $u+\tau$. In the
two-column chart, the reciprocal invariant has a pole at
$\xi_1+\gamma$ and is generically regular at $\xi_1+\gamma+\tau$.
Indeed one can replace $f_i$ by its numerator by a common scalar
gauge, and then the reciprocal invariant is
$W_{02}(s)W_{02}(s-\gamma)/(H_2W(s-\gamma)W(s+\gamma))$.
In that gauge $W=\theta(s-\xi_1)\theta(s-\xi_2)\mathcal B(s)$,
with
\begin{align*}
 \mathcal B(s)={}&Y_2\theta(s-\xi_1-\gamma)\theta(s-\xi_2+\gamma)\\
               &-Y_1\theta(s-\xi_1+\gamma)\theta(s-\xi_2-\gamma).
\end{align*}
This numerator-gauge formula continues meromorphically to
the periodic level. Here
$\mathcal B(\xi_1)=-H_1\theta(\gamma)\theta(r)$.
Both numerator minors are nonzero at the pole generically
because the first column has its two prescribed zeros
at $\xi_1,\xi_1+\gamma$ and the other terms are separated there.
On the periodic level take $r\to\gamma$ for the $b-c_R$ branch
and $r\to\gamma+1$ for the $b+c_R$ branch. The second test
uses $b(r+1)=b(r)$ and $c_R(r+1)=-c_R(r)$. In each test
$Y_1$ has a pole and $\mathcal B/Y_1$ tends to
$-\theta(s-\xi_1+\gamma)\theta(s-\xi_2-\gamma)$.
Its zeros miss the half-period test points
$\xi_1+\tau,\xi_1+2\gamma+\tau$ and $\xi_1+2\gamma$ modulo
the doubled lattice in the limit. The displayed invariant
therefore distinguishes the two periods on each regular branch.

For the standard XYZ Baxter equation the invariant is $\tau$-periodic.
Under $s\mapsto s+\tau$, the normalized eigenvalue acquires
$\pm q^{-1}$ and the ratio $d(s+\gamma)/d(s)$ acquires $q^{-2}$
\cite[(2.30)--(2.31)]{NT}. Thus even on
\eqref{eq:oval23-periodic-level}, the eigenline correspondence
does not give a scalar gauge between the source and physical
Baxter opers at the same step. At $g=\gamma$ the two ordered Lax
marks therefore recover the signed Lam\'e and XYZ eigenlines at trace
zero and both XXZ roots in the nodal limit. At nonzero trace only
the two odd periodic Bell eigenlines are recovered, on the indicated
level and at generic fixed site lifts. An oper transform would have
to account for the half-period behavior of the two frames, for instance
by changing the cyclic vector or constructing a nonlocal kernel.
The physical boundary comparison at generic coupling and in higher
rank remains open.

\subsection{The differential and nodal limits to ovals 4 and 5}
\label{sec:dual2-to-oval4-limits}
\label{sec:limit-2-4}
On $2\to4$ write $z=e^{2\pi i u}$, $q=e^{2\pi i h}$ and
$x_a=e^{h c_a}$. Keep the elliptic curve, $c_a$ and the theta
sections $s_a$ fixed as $h\to0$. In additive coordinates a transported
component is $T_a s_a(u)=e^{h c_a}s_a(u+h)$. Replacing the $j$th
row $T_a^j$ by $(T_a-1)^j$ preserves each consecutive-row determinant.
After division by $h^j$ the new row tends to $(\partial_u+c_a)^j s_a$.
Thus the minor of size $k$ divided by $h^{k(k-1)/2}$ is the elliptic
jet Wronskian of oval~4. On the proper-rank chart these are limits
of flags, and simple separated roots of the normalized sections
specialize with their multiplicities.

The same row operation degenerates the particle Hamiltonians. To
retain the coupling, set $x_a=e^{\epsilon c_a}$ and $h=\epsilon\alpha$
in the odd theta matrix of Theorem~\ref{thm:zotov-oval2}. Its row $k$
in column $a$ is the $k$th power of
$e^{\epsilon c_a}e^{-\epsilon\alpha\partial_U}$
acting on $\vartheta(U+t_a\mid\widetilde\tau)$, where $U$ is Zotov's
additive spectral parameter. The divided difference of order $k$ tends to
\[
 (c_a-\alpha\partial_U)^k\vartheta(U+t_a\mid\widetilde\tau).
\]
The triangular row transformation has determinant
$\epsilon^{-N(N-1)/2}$, which cancels between the numerator and
denominator of $D(U)/D(0)$. This is Zotov's trigonometric-to-rational
limit \cite[(6.30)--(6.31)]{ZotovKS2026}. Setting $U=-u$ and
$\alpha=1$ recovers the jet convention above by oddness. The
resulting determinant gives the commuting system of
Theorem~\ref{thm:zotov-oval4}.

On an open family with $h$ close to zero, nonvanishing of $\det M$ at
a regular point follows by the confluence of the normalized rows and
their site kernels to the regular electric chart of oval~4. The same
rows give $M_h\to M_0$ and all $u$ derivatives locally there.
Consequently
\[
 \frac{1}{h}\left[\frac{\vartheta(u)}{\vartheta(u+h)}
               B_h(u)-I\right]
 \longrightarrow \partial_u(M_0/\vartheta(u))(M_0/\vartheta(u))^{-1}
\]
at regular $u$. This is the unit-coupling electric eCM connection
derived in oval~4, with the scalar gauge displayed.

On \phantomsection\label{sec:limit-2-5}$2\to5$ fix $q$, the twists $x_a$ and the multiplicative
parameters $p_a$, and let $\omega\to0$. In the degree-one chart the
theta component becomes $1-p_a/z$. Multiplication of row $j$ by
$q^j z$ gives $x_a^j(q^jz-p_a)$, the polynomial cyclic matrix of
oval~5. Equivalently only the modes $n=0,1$ remain in $\mathbb L_2$,
so its top determinant is $\det(I-z^{-1}SP)$, with
$P=\operatorname{diag}(p_a)$ and $S=V^{-1}\operatorname{diag}(q^{-j})V$
in the Vandermonde frame $V_{ja}=x_a^j$, $0\le j<N$.

For the two-color matrix above the Hamiltonians are
$\big[(x_1-tx_0)p_0+(tx_1-x_0)p_1\big]/(x_1-x_0)$ and $tp_0p_1$.

\subsection{The quantum elliptic-momentum RS pencil}
\label{sec:quantum-2}
The degeneration $p=0$ leaves the momentum elliptic parameter $\omega$.
The particle shift $T_a$ sends $x_a$ to $Qx_a$, where $Q=q_{\rm s}$
is independent of the coupling $t=q^{-1}$ in the oper convention.
Here $Q$ denotes the shift parameter. We distinguish the scalar
$s=t/Q$ in the Pieri rule and its reciprocal $\beta=Q/t$ in the
Laumon convention from the spectral weights $s_i$. Put
$\Delta(x)=\prod_{a<b}(x_a-x_b)$. At $p=0$ each pair in
\eqref{eq:qup-dell-current} contributes
$(t^{n_a}x_a-t^{n_b}x_b)/(x_a-x_b)$. The surviving elliptic momentum parameter $\omega$
therefore deforms the Macdonald current into an infinite difference
operator. With $|n|=\sum_a n_a$, $d(n)=\sum_a n_a(n_a-1)/2$ and
$\Theta_\omega(v)=\sum_{k\in\mathbb Z}(-v)^k\omega^{k(k-1)/2}$,
its alternant formula is
\begin{align}
 \mathcal D_{0,\omega}(z)
 &=\sum_{n\in\mathbb Z^N}(-z)^{|n|}
 \omega^{d(n)}
 \frac{\Delta(t^{n_1}x_1,\ldots,t^{n_N}x_N)}{\Delta(x)}
 \prod_aT_a^{n_a}  \notag\\
 &=\frac{1}{\Delta(x)}
   \det_{a,j}\!\left[x_a^{N-j}\Theta_\omega(zt^{N-j}T_a)\right].
 \label{eq:qup-alternant}
\end{align}
The determinant expands with one entry from each particle row.
Entries from different rows commute, and within each entry the power
of $x_a$ precedes the translation. Expanding the theta series in the
second line proves the first line term by term. Replacing $T_a$ by the
classical momentum $p_a$ recovers the oper alternant of
Theorem~\ref{thm:zotov-oval2} with spectral argument
$z_{\mathrm{oper}}^{-1}=z$. Thus the wavefunction is acted on
by the particle translations, and the Wronskian zero divisor describes
the corresponding characteristic data.

Here is a spectral calculation on symmetric polynomials. For a
partition $\lambda_1\ge\cdots\ge\lambda_N\ge0$, put
\[
 d_\lambda(z)=\prod_{a=1}^N\Theta_\omega
       (zq_{\rm s}^{\lambda_a}t^{N-a}).
\]
The operator \eqref{eq:qup-alternant} is triangular on the monomial
symmetric functions of each fixed degree, with diagonal $d_\lambda(z)$
\cite[eqs.~(49)--(51)]{QUpMMZ}. Indeed the alternating numerator is
divisible by $\Delta$. Its maximal dominant exponent comes from pairing
the ordered powers $\lambda_a$ with the ordered staircase $N-a$;
all other pairings give dominated partitions after division.
The current is expanded in powers of $-z$, so $[(-z)^r]d_\lambda(z)
=(-1)^r[z^r]d_\lambda(z)$. For a triangular joint eigenvector with
leading term $m_\lambda$, \eqref{eq:qup-dell-pencil} consequently forces
\[
 E_r(\lambda)=
 \frac{[(-z)^r]d_\lambda(z)}{[z^0]d_\lambda(z)}
\]
when the denominator is nonzero. This triangular calculation only
determines the candidate eigenvalues. Write $D(z)=\mathcal D_{0,\omega}(z)$,
$D_0=[z^0]D(z)$, $d_0=[z^0]d_\lambda(z)$ and $Q=q_{\rm s}$.
The proposed MMZ polynomial is the finite specialization of the array
in \cite[(16) and the following product]{QUpMMZ}. Equations
(23)--(24) of that paper describe the Schur-dual family. For the
polynomial $P_\lambda^{(Q,t,\omega)}$ itself the spectral assertion is
\begin{equation}\label{eq:dual-ers-partition-pencil}
 d_0D(v)P_\lambda^{(Q,t,\omega)}
   =d_\lambda(v)D_0P_\lambda^{(Q,t,\omega)}.
\end{equation}
Indeed, wherever $D(u)$ is invertible and $d_\lambda(u)\ne0$,
this pencil gives $D(u)^{-1}D(v)P_\lambda
=d_\lambda(v)P_\lambda/d_\lambda(u)$.
Equation (52) of \cite{QUpMMZ} prints $D(v)D(u)^{-1}$. Its
corresponding eigenvector is $D(u)P_\lambda$. In (51)--(53) the
listed monomial basis is a column of functions. Consequently
composition of two operators reverses the order of the two matrices
acting on that column. This explains the order in the degree-two
calculation (54). A check on the example preceding (57) is available at $N=3$, $t=Q$.
Here $D(z)=\Delta^{-1}\prod_i\Theta_\omega(zT_i)\Delta$.
Thus $s_{(2,2)}=\det[x_i^{\lambda_j+3-j}]/\Delta(x)
=m_{(2,2)}+m_{(2,1,1)}$ is the wave for $\lambda=(2,2,0)$.
The Schur-dual polynomials enter the other particle polarization
\cite{QUpMMZ,QUpMM}. The all-partition eigenfunction statement at generic coupling was
proposed before (57) of \cite{QUpMMZ}. Below we verify the one-row
formula and construct the unique monic joint polynomial for every
partition by branching (Theorem~\ref{thm:dual-all-rank-pieri}).
Identifying a separately defined array with this wave requires
matching its coefficients.

For generic spectral characters $s_i$ the elliptic Noumi-Shiraishi
array is a series in the chamber variables $x_{i+1}/x_i$, multiplied
by a leading shift character. Its proposed scalar current is
$d_s(z)/[z^0]d_s(z)$ with $d_s(z)=\prod_i\Theta_\omega(zs_i)$.
The opposite order $x_i/x_{i+1}$ in the flag variables requires
reversing their order. At $s_i=t^{N-i}Q^{\lambda_i}$ the last-column
entries $k_i$ of the array acquire a numerator factor
\[
 (Q^{\lambda_{i+1}-\lambda_i};Q,\omega)_{k_i},\qquad
 (u;Q,\omega)_k=\prod_{j=0}^{k-1}\Theta_\omega(Q^ju).
\]
Thus $0\le k_i\le\lambda_i-\lambda_{i+1}$ at regular parameters.
Removing these boxes gives an interlacing partition in rank $N-1$.
Induction proves termination. This argument proves polynomiality
independently of the eigenfunction assertion. The specialization
$t=Q^{-l}$ (equivalently $\beta=Q^{l+1}$),
$l\in\mathbb Z_{\ge0}$, at generic spectral character
leads instead to the elliptic Baker-Akhiezer reduction
\cite[\S2.3]{EllipticTriad}.

For $N=2$ write $\Theta=\Theta_\omega$. Acting on $x_1+x_2$, the
numerator of \eqref{eq:qup-alternant} equals
$(x_1^2-x_2^2)\Theta(ztq_{\rm s})\Theta(z)$: the two terms in
$x_1x_2$ have opposite signs. Thus the degree-one polynomial is an
exact common eigenvector even before taking ratios. At $\omega=0$ its
eigenvalue current is $(1-ztq_{\rm s})(1-z)$, with the Macdonald
eigenvalues $1+tq_{\rm s}$ and $tq_{\rm s}$ in our signed-mode
convention. This boundary tests both the shift and the coupling.

\subsubsection{Equivariant elliptic genera and the zero-instanton degree}
\label{sec:dual-ers-elliptic-genera}
There are two elliptic parameters in the affine Laumon construction.
Keeping track of their separate origins explains why the same series is
relevant to both Ruijsenaars ovals. Let $\mathcal L_{\mathbf d}$ be
the rank-$N$ affine Laumon space of multidegree
$\mathbf d=(d_1,\ldots,d_N)$. Its points are framed periodic flags of
torsion-free sheaves on $\mathbb P^1\times\mathbb P^1$, parabolic
along $\mathbb P^1\times\{0\}$. A full turn of the flag tensors the
sheaf by this divisor. Let $T$ be the product of the framing torus
and the two coordinate tori. At generic equivariant parameters the
fixed points of each degree form a finite set indexed by colored
partitions. Write $\mathbf y^{\mathbf d}=\prod_i y_i^{d_i}$.

\begin{definition}\label{def:laumon-ell-series}
In the cotangent-weight convention the normalized localized elliptic
genus series is
\begin{equation}
 Z_{\rm ell}(\mathbf y;\omega,\mu)
 =\sum_{\mathbf d\ge0}\mathbf y^{\mathbf d}
   \sum_{F}\prod_{\rho}
        \frac{\Theta_\omega(\mu\rho)}{\Theta_\omega(\rho)} .
 \label{eq:laumon-ell-genus}
\end{equation}
The inner sum runs over the fixed points $F\in\mathcal L_{\mathbf d}^T$.
The product runs over the $T$-weights $\rho$ of the cotangent space at
$F$, counted with multiplicity, and $\mu$ is the multiplicative mass. We have suppressed the scalar mass factor depending only
on the dimension in each degree.
\end{definition}

Awata, Kanno, Mironov and Morozov obtain this fixed-point series by
taking the invariant part of the instanton tangent character under the
cyclic group defining the parabolic structure. The resulting colored
products give the elliptic lift of the Shiraishi function, with the
degree and mass conventions of \cite[\S8]{LaumonELS}.
The parameter $\omega$ enters every local contribution. The other
parameter $p=\prod_{i=1}^{N}y_i$ records a complete turn of the
degree variables, in the homogeneous grading of \cite[(5.6)]{QLowADHM}.

\begin{proposition}\label{prop:laumon-genus-boundaries}
At $\omega=0$ the coefficient of $\mathbf y^{\mathbf d}$ in
\eqref{eq:laumon-ell-genus} is
$\chi_T(\mathcal L_{\mathbf d},\Lambda_{-\mu}T^*\mathcal L_{\mathbf d})$.
On the other boundary, eliminate $y_N$ using
$y_N=p/(y_1\cdots y_{N-1})$. The coefficient of $p^0$ is the
elliptic genus series of the finite Laumon spaces, with the same
elliptic parameter $\omega$.
\end{proposition}
\begin{proof}
Since $\Theta_0(v)=1-v$, the fixed-point factor becomes
$(1-\mu\rho)/(1-\rho)$. The numerator is the character of the
alternating exterior powers and the denominator is the equivariant
$K$-theory Euler class. Localization gives the first assertion.
For the second, a degree contributes
$p^{d_N}\prod_{i<N}y_i^{d_i-d_N}$. Thus only $d_N=0$ survives.
For these dimension vectors the last space of the chainsaw quiver
vanishes, leaving the handsaw presentation of the finite Laumon space
\cite[\S5.1]{QLowADHM}. The remaining fixed-point factors still have
the full theta dependence.
\end{proof}

The $p=0$ defect series takes the form of
an elliptic hypergeometric series in the ratios $x_i/x_{i+1}$
\cite[\S4.7, (4.22), version 3]{KS}. These are the chamber variables of the
elliptic-momentum problem. For two particles the holomorphic block,
which includes a perturbative prefactor, is annihilated by the explicit
dual eRS difference operator in \cite[(4.24), version 3]{KS}. An equivariant elliptic genus is a
pushforward to a point. Before taking a pushforward, equivariant
elliptic cohomology is a sheaf on
$X_*(T)\otimes_{\mathbb Z}\mathcal E_\omega$, where $X_*(T)$ is
the cocharacter lattice and
$\mathcal E_\omega=\mathbb C^\times/\omega^{\mathbb Z}$.
A correspondence acting on that sheaf must also specify the elliptic
Thom line and how its local sections glue. Yang and Zhao construct
elliptic quantum-group actions for Nakajima quiver varieties
\cite{LaumonYZ}. Rim\'anyi, Tarasov and Varchenko give elliptic stable
envelopes for cotangent bundles to partial flag varieties
\cite{LaumonRTV}. For the union of cotangent bundles of Grassmannians,
Felder, Rim\'anyi and Varchenko realize the dynamical elliptic quantum
group for $\mathfrak{gl}_2$ by difference operators on equivariant
elliptic cohomology \cite{LaumonFRV}. For the affine Laumon pencil the remaining problem
is to construct the relevant correspondences on these parabolic-sheaf
spaces and recover \eqref{eq:qup-alternant} in the particle
polarization at generic parameters. The fixed-point formula gives a candidate wavefunction on
which to test it.

\subsubsection{The one-row polynomial pencil}
The branching rule of the elliptic array is particularly simple for
a single row. Write $\Theta=\Theta_\omega$ and set
\[
 b_l=\prod_{j=0}^{l-1}\frac{\Theta(tQ^j)}{\Theta(Q^{j+1})},
 \qquad b_0=1 .
\]
For a row of length $m$, the interlacing row has length $m-k$.
The last-column factors of \cite[(16)]{QUpMMZ} telescope to
\[
 \frac{(Q^{-m};Q,\omega)_k\,(Q^{1-k}/t;Q,\omega)_k}
      {(Q^{1-m}/t;Q,\omega)_k\,(Q^{-k};Q,\omega)_k}
     =\frac{b_k b_{m-k}}{b_m},\qquad 0\le k\le m .
\]
The equality uses $\Theta(v^{-1})=-v^{-1}\Theta(v)$. Iteration yields
the following normalized wave.

\begin{proposition}\label{prop:dual-rs-one-row}
For all $N\ge2$, $m\ge0$ and generic parameters, put
\[
 P_{(m)}(x)=b_m^{-1}\sum_{\substack{\alpha_i\ge0\\|\alpha|=m}}
   \prod_{i=1}^N b_{\alpha_i}x_i^{\alpha_i},\qquad
 d(z)=\Theta(zQ^m t^{N-1})\prod_{j=0}^{N-2}\Theta(zt^j).
\]
Then $[z^0]d(z)\,D(v)P_{(m)}=d(v)D_0P_{(m)}$.
In rank two, multiplication by powers of $x_1x_2$ gives the statement
for every dominant integral weight.
\end{proposition}
\begin{proof}
Reverse the staircase columns in \eqref{eq:qup-alternant}. Up to a
constant independent of $z$, the coefficient of $x^\beta$ in
$\Delta(x)D(z)P_{(m)}$ is
\[
 F_\beta(z)=
 \det_{\substack{1\le i\le N\\0\le j<N}}
 \bigl[b_{\beta_i-j}\Theta(zt^jQ^{\beta_i-j})\bigr],
 \qquad |\beta|=m+\tbinom N2 ,
\]
where $b_l=0$ for $l<0$. Put $a=t/Q$. Multiplying row $i$ by
$\prod_{h=0}^{N-2}\Theta(aQ^{-h}u)/b_{\beta_i}$,
$u=Q^{\beta_i}$, identifies its $j$th entry with $f_j(u)$, where
\[
 f_j(u)=\Theta(za^ju)
       \prod_{h=0}^{j-1}\Theta(Q^{-h}u)
       \prod_{h=j}^{N-2}\Theta(aQ^{-h}u).
\]
The zero entries for $\beta_i<j$ are included in this formula.
These degree-$N$ theta sections have the same multiplier in $u$.
Evaluation at $1,Q,\ldots,Q^{N-1}$ is injective for distinct points
modulo $\omega^{\mathbb Z}$ and $zt^{N-1}\notin\omega^{\mathbb Z}$.
Indeed a nonzero section vanishing at all these points would have
their product as its Abel product, which gives
$zt^{N-1}\in\omega^{\mathbb Z}$. The evaluation matrix is triangular.
Its diagonal in position $j$ contains $\Theta(zt^j)$.
At $z=t^{-j}$, $0\le j<N-1$, the evaluation is still injective at
generic parameters, but its columns are dependent. Hence the sections
are dependent and $F_\beta(t^{-j})=0$ for every $\beta$.

As a function of $z$, $F_\beta$ has degree $N$ and multiplier
$(-1)^Nz^{-N}Q^{-m}t^{-\binom N2}$ under $z\mapsto\omega z$.
The $N-1$ prescribed zeros and this multiplier force its remaining
factor to be $\Theta(zQ^mt^{N-1})$. Thus every $F_\beta(z)$ is a
constant times $d(z)$, including the identically zero coefficients.
Taking the zero mode proves the pencil identity. Initially one may
take $0<|\omega|<1$, and then expand at $\omega=0$. Finally,
multiplication by $(\prod_i x_i)^l$ changes the spectral argument
from $z$ to $Q^lz$. In rank two write a dominant weight as
$(m+l,l)$ to obtain the last assertion.
\end{proof}

\input{sections/quantum-dual-dominance}
\input{sections/quantum-dual-intervals}
\input{sections/quantum-dual-two-columns}
\input{sections/quantum-dual-two-layer}
\input{sections/quantum-dual-branch-induction}
\input{sections/quantum-dual-pieri}
\input{sections/quantum-dual-interior-minors}
\input{sections/dual-four-tail-two-box}
\input{sections/quantum-dual-period}

\paragraph{Comparison with the partition array.}
Theorem~\ref{thm:dual-all-rank-pieri} fixes the monic polynomial
wave uniquely for every partition of length at most $N$. For example,
at $N=3$ the partition $(3,2,0)$ has joint spectral weights $t^2Q^3,tQ^2,1$. Identifying another
proposed array with this monic wave requires comparing its
coefficients or its branching rule. The commutativity proof is
independent of this identification. The ancillary files give direct checks
of the commutators in ranks three and four.

\input{sections/rep-daha-2}
\input{sections/rep-cartantwo}
\input{sections/rep-strips}
\input{sections/rep-reversal}
\input{sections/rep-wall}

%% file: sections/dual-rs-gluing.tex
\subsubsection{Node identifications and the conjugate momenta}\label{par:glueform}
We can read the conjugate variables directly from the nodes of the
limiting spectral curve. Return to the fixed chart of
Section~\ref{par:hom2}, with $\xi_a=e^{2\pi i q_a}$,
$t=e^{2\pi i\eta}$, $v=t^{1-N/2}\lambda$ and $Z=e^{2\pi i z}$.
Fix $\omega,t$ and take $\prod_a P_a=\prod_a\xi_a=1$.
In the multiplicative frame put
\[
 R_j(v)_a=\xi_a^j\theta_\omega(P_a t^j v),\qquad
 D(v)=\det(R_0(v),\ldots,R_{N-1}(v))
\]
with the $R_j$ as rows. Assume the roots $\rho_i$ of $D$ are simple
and disjoint from their $t$-translates on $\mathbb C^\times/\omega^{\mathbb Z}$.
The normalization of $C$ is the graph $Z=D(v)/D(v/t)$.
To specify a line on $C$ one identifies its fibers at
$(\infty,t\rho_i)$ and $(0,\rho_i)$ for every $i$.

Write $r=N-1$ and let $A(v)$ be the determinant of the first $r$
rows on columns $2,\ldots,N$. Take the regular chart of
Proposition~\ref{prop:apexnew-graph}, with simple roots $v_b$ of
$A$ and $D(v_b)D(v_b/t)\ne0$. The first $r$ rows on all $N$
columns are independent everywhere, by $A\ne0$ off the retained
roots and $D\ne0$ at those roots. Their signed cofactor column
$k(v)$ generates the kernel line $\ell$, with $k_1=A$.

Projection of $\ell$ to the first particle gives the retained
scheme $B$ cut out by $A=0$ on the graph. At each root $v_b$ write
\[
    Z_b=e^{2\pi i z_b}=D(v_b)/D(v_b/t),\qquad
    \lambda_b=t^{N/2-1}v_b .
\]
The source gluing of Section~\ref{par:hom2} identifies the two
right kernels. In the cofactor frame the gluing scalar of $\ell$
from infinity to zero is given by
\begin{equation}\label{par:gdef}
 \operatorname{diag}(\xi_a^{-1})k(t\rho_i)=g_i k(\rho_i),
 \qquad g_i=\xi_1^{-1}\frac{A(t\rho_i)}{A(\rho_i)}.
\end{equation}
Indeed, take the first component in the displayed identity. Since
$A(\omega v)=(-1)^r v^{-r} t^{-r(r-1)/2}P_1 A(v)$, dividing the
multiplier $P_1$ of $F_1$ by that of $A$ gives the fixed multiplier
$(-1)^r v^r t^{r(r-1)/2}$ for $\ell$ on the normalization. Its
moving data are in the gluing. The dual line $Q=\ell^\vee$ has
the inverse identifications.

\begin{theorem}\label{par:angles}
On compatible lifts $\rho_i=e^{2\pi i s_i}$, $\sum ds_i=0$, the form of the centered phase space is
\[
 \Omega=\sum_i d\log g_i\wedge ds_i
       =\sum_{i=1}^{N-1}d\log(g_i/g_N)\wedge ds_i .
\]
\end{theorem}
\begin{proof}
Choose lifts giving $D(v)\propto\prod_i\theta_\omega(v/\rho_i)$ and $A(v)\propto\prod_b\theta_\omega(v/v_b)$, and write $v_b=e^{2\pi i u_b}$. With $f(w)=\theta_\omega(w)/\theta_\omega(w/t)$, inversion of theta gives
\[
       Z_b=\prod_i f(v_b/\rho_i),\qquad
       g_i=t^r\xi_1^{-1}\prod_b f(v_b/\rho_i)^{-1}.
\]
Since $d\log f(v_b/\rho_i)$ is proportional to $du_b-ds_i$, its wedge products with $du_b$ and $ds_i$ coincide. The common factor contributes zero by centering. Now \eqref{par:sep} is $-\sum_b d\log Z_b\wedge du_b$, proving the claim.
\end{proof}
Thus $\{\log(g_i/g_N),s_j\}=\delta_{ij}$ for $i,j<N$. The $s_i$ commute. Forgetting the identifications would discard every conjugate direction in this formula.

\subsubsection{Recovering the particles from the nodes}
For a trial particle $(P,\xi)$ at oval~2, look for a nonzero homomorphism $\ell\to F_P$ on the normalization descending across all nodes. Here $F_P$ has period $P$ and its gluing is $\xi^{-1}$. In the cofactor frames this is exactly
\begin{equation}\label{par:nodalinverse}
 \begin{aligned}
 h(\omega v)&=(-1)^r v^{-r}t^{-r(r-1)/2}P\,h(v),\\
 h(t\rho_i)&=\xi\,g_i h(\rho_i),\qquad i=1,\ldots,N .
 \end{aligned}
\end{equation}
Replacing $P$ by $\omega P$ multiplies the representative by $v$ and
sends $\xi$ to $t\xi$, as required by the particle period. These
equations have $r=N-1$ unknown theta coefficients and $N$ evaluations.
At $N=2$ the multiplier is $-P/v$, so $h(v)=\theta_\omega(v/P)$
up to a scalar. Eliminating $\xi$ gives
\[
 \frac{g_1}{g_2}=
 \frac{\theta_\omega(t\rho_1/P)\theta_\omega(\rho_2/P)}
      {\theta_\omega(\rho_1/P)\theta_\omega(t\rho_2/P)} .
\]
The right side is a degree-two elliptic function of $P$ for disjoint
zero and pole divisors. The two cofactor entries are
$\theta_\omega(v/P_1)$ and $-\theta_\omega(v/P_2)$ since $P_1P_2=1$.
When $P_1,P_2$ are distinct on the elliptic curve they exhaust the
solutions, and each gives $\xi$ from either node equation.

\par\smallskip\noindent\textbf{Why this inverse is exact in higher rank.}\enspace
Let $\bar F$ denote the trial flat line with data $(P,\xi)$.
In the normalization sequence for $Q\otimes\bar F|_C$, the pullback
has degree $r$ on the elliptic normalization and hence no $H^1$.
The boundary map takes the $N$ differences in
\eqref{par:nodalinverse}. Pushing forward over the space of trial
characters gives a two-term complex of vector bundles of ranks
$r,N$. Its cokernel is the $R^1$ in \eqref{par:inverse}, since
the universal line there has fiber $\bar F^\vee$. Thus the maximal
minors of the $N$ by $N-1$ evaluation matrix cut out the particle
scheme with its multiplicities on the quotient locus. This inverse
from the gluing data leaves the particles unordered.

\par\smallskip\noindent\textbf{Electric momenta.}\enspace
Reverse the columns so that the preceding principal divisor in
Section~\ref{sec:dual2-exact-symplectic} is the retained one.
In that section's additive variables use $h=-\eta$, $z_i=-s_i$,
$y_b=-u_b$ and $x_k=\xi_{N+1-k}$. In the odd theta frame this gives
\[
 Y_i^{(N)}=t^{r/2}g_i^{-1}\prod_{l\ne i}
          \frac{\vartheta(s_i-s_l+\eta)}{\vartheta(s_i-s_l-\eta)} .
\]
The factor $t^{r/2}$ comes from
$\theta_\omega(e^{2\pi i u})=\mathrm{const}\,e^{\pi i u}\vartheta(u)$
in \eqref{par:gdef}, with compatible lifts.
The pair factors contribute zero to the summed two-form, since each pair contributes a differential in the difference wedged with that difference. Thus the electric momenta differ from inverse line identifications by an explicit position-dependent factor. This statement does not identify the two families of Hamiltonians under mirror symmetry.

\subsubsection{Products, Bethe equations and the finite ambiguity}
Continue in the multiplicative frame of oval~2. Write $A$ for the retained determinant and $A_2$ for the next tail determinant on columns $3,\ldots,N$ with first $N-2$ rows, taking $A_2=1$ in rank two. The adjacent-minor identity at a regular zero $v_b$ of $A$ gives
\begin{equation}\label{par:terminal}
 Z_b=\frac{D(v_b)}{D(v_b/t)}
 =-\frac{\xi_2}{\xi_1}\frac{A(tv_b)}{A(v_b/t)}
                         \frac{A_2(v_b)}{A_2(tv_b)} .
\end{equation}
Indeed apply the Desnanot-Jacobi identity to rows $0,\ldots,N-1$ deleting the first and last rows and the first two columns, and evaluate at $v_b$ and $v_b/t$. The common complementary minor cancels. This is the last Bethe equation. Applying the same operation to each shorter tail gives the preceding equations.

\par\smallskip\noindent\textbf{The product calculation.}\enspace
Choose the roots $v_b$ and the roots $w_j$ of $A_2$ in lifts with theta product representatives. Theta inversion gives
\[
 \prod_b\frac{A(tv_b)}{A(v_b/t)}=(-1)^r t^{r^2},\qquad
 \prod_b\frac{A_2(v_b)}{A_2(tv_b)}
 =t^{-r(r-1)}\prod_j\frac{A(w_j)}{A(w_j/t)} .
\]
Each diagonal term of the first product contributes $-t$ and each unordered off-diagonal pair $t^2$. The second formula applies inversion to each pair $(v_b,w_j)$. Induction on \eqref{par:terminal}, without centering the shorter tails, gives
\[
 \prod_b Z_b=t^{N(N-1)/2}\frac{\prod_a\xi_a}{\xi_1^N}.
\]
Indeed the factor before the shorter product is $t^r(\xi_2/\xi_1)^r$. For centered particles the multiplier of $A$ gives $\prod_b v_b=P_1t^{-r(r-1)/2}$. Hence, in compatible lifts,
\[
 \prod_b\lambda_b=P_1,\qquad
 \prod_b Z_b=t^{N(N-1)/2}\xi_1^{-N},\qquad
 \prod_i g_i=t^{N(N-1)/2}.
\]
Indeed, multiplying the gluing formulas in the proof of
Theorem~\ref{par:angles} gives
$\prod_i g_i=t^{Nr}\xi_1^{-N}/\prod_b Z_b$.

For $B$ in the regular image with distinct flat factors, these
products determine $P_1$ and give $N$ choices of $\xi_1$. A change
$(Z_b,v_b)\mapsto(t^{-N}Z_b,\omega v_b)$ multiplies $P_1$ by
$\omega$ and the set of choices of $\xi_1$ by $t$, exactly the
particle period. Every choice occurs by simultaneous rescaling
$\xi_a\mapsto\zeta\xi_a$, $\zeta^N=1$, which rescales the rows.
Interpolation in Section~\ref{sec:dell-quot} fixes $C$, and the
chosen lift fixes $Q=\mathcal O_C(B)\otimes\bar F_1^{-1}|_C$.
Formula \eqref{par:inverse} recovers all particles, with one
distinguished and the others unordered.

Thus the fixed product selects a slice for common scaling with
residual group $\mu_N$. At $N=2$ the single ratio $g_1/g_2$
gives the angle and the two lifts differ by a simultaneous sign.

%% file: sections/quantum-dual-dominance.tex
\subsubsection{Quantum commutativity on covers in dominance order}
\label{sec:dual-ers-dominance}
The alternant gives an exact constraint on every possible matrix
element of a commutator nearest the diagonal. Here $Q=q_{\rm s}$,
$D(z)=\mathcal D_{0,\omega}(z)$ and $H_r=D_0^{-1}D_r$ in the
signed Laurent expansion of \eqref{eq:qup-alternant}. Write
$\mu\leq\lambda$ in dominance order if the partitions have equal
size and every initial sum of the parts of $\mu$ is at most the
corresponding sum for $\lambda$. A cover $\lambda\gtrdot\mu$ means
that no partition lies strictly between them.

\begin{proposition}\label{prop:dual-ers-dominance-covers}
For all particle numbers and generic $Q,t,\omega$, the normalized
modes commute on the two-dimensional subquotient attached to each
dominance cover $\lambda\gtrdot\mu$. In particular, the coefficient
of $m_\mu$ in $[H_r,H_s]m_\lambda$ vanishes identically for every
pair of modes. This holds to all orders in $\omega$.
\end{proposition}
\begin{proof}
Start with the span of $m_\nu$ for $\nu\leq\lambda$. Quotient by
the span of those $m_\nu$ with $\mu\nleq\nu$. Both spaces are
invariant by triangularity. Exactly $m_\lambda,m_\mu$ survive.
On this quotient write
\[
 D(z)m_\lambda=d_\lambda(z)m_\lambda+b(z)m_\mu,\qquad
 D(z)m_\mu=d_\mu(z)m_\mu.
\]
We show that $b$ is a constant linear combination of the two
diagonal sections.

Put $\delta_a=N-a$, $\beta=\delta+\mu$ and $\Theta=\Theta_\omega$.
In the coefficient of $x^\beta$ in $\Delta D(z)m_\lambda$ a term
comes from a permutation $\alpha$ of the parts of $\lambda$ and a
permutation $l$ of $\delta$ with $\alpha+l=\beta$. Its theta
product is $\prod_a\Theta(zQ^{\alpha_a}t^{l_a})$, with the sign
of the permutation of $\delta$. This coefficient equals $b(z)$
plus a constant multiple of $d_\lambda(z)$. Indeed
$[x^\beta]\Delta m_\nu$ vanishes unless $\mu\leq\nu$, by taking
initial sums, and is one at $\nu=\mu$.

By the cover criterion \cite[Prop.~2.3]{BrylawskiDominance}, there
are positions $i<j$ with $\lambda=\mu+e_i-e_j$. Either $j=i+1$
or $\mu_i=\cdots=\mu_j$. This criterion also applies for at most
$N$ parts, since every partition above $\mu$ has at most as many
nonzero parts as $\mu$. Whenever an initial sum of $\mu$ equals
that of $\lambda$, the corresponding initial sums of $\alpha$
and $l$ must attain their separate maxima. Thus all rows outside
$[i,j]$ give the same theta factors as in both diagonals.
If $j=i+1$, there are already $N-2$ such common factors.

In the remaining case put $k=j-i+1$, $a=\mu_i$ and
$w=zQ^{a-1}t^{N-j}$. On this interval $\alpha$ has one entry
$a+1$, one entry $a-1$ and all others equal to $a$. The identity
$\alpha+l=\beta$ forces $a+1$ to occur immediately above $a-1$,
because the two changed staircase powers must be exchanged. All
such transpositions have the same sign. After removing the factors
outside the interval, the off-diagonal alternant coefficient is
therefore, up to that sign,
\[
 \sum_{h=0}^{k-2}
   \Theta(wQ^2t^h)\Theta(wt^{h+1})
   \prod_{\substack{0\leq l<k\\ l\ne h,h+1}}\Theta(wQt^l).
\]
For $1\leq m\leq k-2$ set $w=(Qt^m)^{-1}$. Only the terms
$h=m-1$ and $h=m$ can survive. Their remaining unequal factors are
\[
 \Theta(Q/t)\Theta(1/Q)\Theta(t),\qquad
 \Theta(Q)\Theta(t/Q)\Theta(1/t).
\]
They have opposite values by theta inversion. The intermediate
factors $\Theta(wQt^m)$ consequently divide the sum at generic
parameters, when their zeros are distinct modulo $\omega^{\mathbb Z}$.
Both diagonals contain these same factors. Together with the
outside rows this gives $N-2$ common factors for
$b,d_\lambda,d_\mu$ in both cases.

All three undivided sections have multiplier
$(-1)^Nz^{-N}Q^{-|\lambda|}t^{-\binom N2}$ under
$z\mapsto\omega z$. After division their quotients belong to the
same degree-two line bundle on the elliptic curve. Its space of
sections has dimension two, and the two diagonal quotients are
independent for generic parameters because their zero divisors differ.
Hence $b=u d_\lambda+v d_\mu$ with $u,v$ independent of $z$.
In particular
\[
 D(z)(m_\lambda-v m_\mu)=d_\lambda(z)(m_\lambda+u m_\mu).
\]
Taking the zero mode on both sides and applying $D_0^{-1}$ proves
that $m_\lambda-v m_\mu$ is a common eigenvector of the normalized
pencil. The other common eigenvector is $m_\mu$. The identity holds
for generic $0<|\omega|<1$ on this finite-dimensional quotient and
also in the expansion at $\omega=0$, where $D_0$ is the identity.
\end{proof}

For $2\leq k\leq N$ the only partition strictly below the hook
$\lambda=(2,1^{k-2})$ is $\mu=(1^k)$. The proof therefore gives an
actual joint eigenpolynomial $m_{(2,1^{k-2})}-v e_k$ alongside the
elementary symmetric function $e_k=m_{(1^k)}$. In degree three this
gives the two lower states $(2,1)$ and $(1,1,1)$ for $N\geq3$.
Together with Proposition~\ref{prop:dual-rs-one-row} it gives a
joint eigenbasis in every degree at most three in every rank. In
higher degrees Proposition~\ref{prop:dual-ers-dominance-covers}
leaves open matrix elements between partitions separated by two or
more covers.

%% file: sections/quantum-dual-intervals.tex
\paragraph{Splitting a dominance interval into particle blocks.}
The same alternant separates certain intervals of arbitrary length.
For $\mu\leq\lambda$, retain the span of $m_\nu$ with $\nu\leq\lambda$
and quotient by the span of those with $\mu\nleq\nu$. Cut the list of
row indices after every $b<N$ at which
$\sum_{i\le b}\lambda_i=\sum_{i\le b}\mu_i$. Denote the resulting
consecutive blocks by $B$ and let $b$ stand for the last index of $B$.

\begin{proposition}\label{prop:dual-rs-block-interval}
On this subquotient the raw current is the tensor product
\[
 D(z)\big|_{[\mu,\lambda]}
   =\bigotimes_B D_{|B|}(zt^{N-b})\big|_{[\mu_B,\lambda_B]} .
\]
Here $D_{|B|}$ denotes \eqref{eq:qup-alternant} with $|B|$ particles.
If the normalized modes commute on each block interval, then they
commute on the whole interval. In particular this holds for arbitrary
interval lengths whenever every block has at most two particles.
\end{proposition}
\begin{proof}
Every intermediate partition attains the same initial sums at the cuts.
Conversely the interval is the product of the block intervals. Indeed
in a block with upper partition $\lambda_B$ and fixed sum the last
part of an intermediate partition is at least $\lambda_b$.
The first part in the next block is at most $\lambda_{b+1}$. Thus the
concatenation of independent choices is a partition.

For $\kappa,\nu$ in this interval form the matrices
\[
 A(z)_{\kappa\nu}=[x^{\delta+\kappa}]\Delta D(z)m_\nu,\qquad
 S_{\kappa\nu}=[x^{\delta+\kappa}]\Delta m_\nu,
 \qquad \delta_i=N-i.
\]
Then $A(z)=S D(z)$ on the quotient, since an intermediate index
contributing to the product must be between $\kappa$ and $\nu$.
The matrix $S$ is triangular with ones on the diagonal.
At each cut, both the permuted staircase and the permuted parts of
$\nu$ must have maximal initial sum, as in
Proposition~\ref{prop:dual-ers-dominance-covers}. Their assignments
can therefore be made independently in each block. Equal parts are
counted only once in a monomial symmetric function. The sign of the
staircase permutation is the product of the block signs. On $B$ the
global staircase is the local one plus $N-b$, which replaces $z$ by
$zt^{N-b}$. This gives the asserted tensor product for $A(z)$ and,
on omitting the theta factors, the corresponding product for $S$.
Multiplication by $S^{-1}$ proves the raw identity.

For the normalized identity remove the zero mode of each raw block on
the left. This leaves the tensor product of its normalized currents,
whose coefficients commute by hypothesis. The global normalization
on the quotient divides this product on the left by its own constant
coefficient. This coefficient and its inverse belong to the same
commuting algebra (the inverse exists formally in $\omega$).
In rank two all modes are generated by the one relative Hamiltonian
and the central simultaneous shift, by the Fourier recurrence. Rank
one is immediate.
\end{proof}

\paragraph{A connected three-row interval.}
Consider $(3,1,0)\gtrdot(2,2,0)\gtrdot(2,1,1)$ in rank three. There
is no cut. Nevertheless all normalized modes commute on the full
interval at generic $Q,t,\omega$. To see the cancellation between the
endpoints, abbreviate
\[
 F_{abc}(z)=\Theta(zQ^a t^2)\Theta(zQ^b t)\Theta(zQ^c).
\]
In the indicated order the alternant coefficient matrix is
\[
 A(z)=
 \begin{pmatrix}
 F_{310}&0&0\\
 -F_{130}&F_{220}&0\\
 -F_{031}&-F_{202}&F_{211}
 \end{pmatrix}.
\]
Indeed, each displayed entry has exactly one staircase assignment.
The diagonal assignments preserve the staircase, and each of the
other three exchanges two powers. In this basis it suffices to
find a constant column with leading entry one whose image under
$A(z)$ is a constant vector times $F_{310}(z)$, since $A(z)=S D(z)$
with $S$ independent of $z$.

Set $z_0=(Qt)^{-1}$ and $b=F_{130}(z_0)/F_{220}(z_0)$.
The middle component of $A(z)(1,b,c)^{\mathsf t}$ is
$-F_{130}+b F_{220}$. It contains $\Theta(z)$ and vanishes at
$z_0$. After division by $\Theta(z)\Theta(zQt)$ this is a section of
the same degree-one line bundle as
$F_{310}/(\Theta(z)\Theta(zQt))$. The middle component is therefore
proportional to $F_{310}$.

For the last component the required cancellation at $z_0$ is
\[
 F_{031}(z_0)F_{220}(z_0)+F_{130}(z_0)F_{202}(z_0)=0.
\]
After common factors are removed this is precisely
\[
 \Theta(t/Q)\Theta(1/t)\Theta(Q)
 +\Theta(t)\Theta(1/Q)\Theta(Q/t)=0
\]
by inversion. Thus $-F_{031}-bF_{202}$ contains $\Theta(zQt)$.
After this factor is removed the quotient belongs to the same
degree-two space as $F_{310}/\Theta(zQt)$ and $F_{211}/\Theta(zQt)$.
These two sections have different zero divisors generically. There
is consequently a constant $c$ for which
$-F_{031}-bF_{202}+cF_{211}$ is proportional to $F_{310}$.
All the multiplier comparisons used here follow directly from
$a+b+c=4$ in the displayed theta products.

The column $(1,b,c)^{\mathsf t}$ gives the joint wave with leading
term $m_{(3,1,0)}$ after taking the zero mode of the resulting pencil
identity. The lower two states are joint eigenvectors by
Proposition~\ref{prop:dual-ers-dominance-covers} on their stable
two-dimensional span. In rank three this accounts for all partitions
of four except $(4)$, already covered by
Proposition~\ref{prop:dual-rs-one-row}. It proves quantum
commutativity on the entire degree-four space in rank three.
Proposition~\ref{prop:dual-rs-block-interval} also applies when this
three-row interval is a block of a larger interval and the other
blocks admit commuting normalized modes. The longer connected interval
$[(2,2,1),(4,1,0)]$ admits a separate finite check, supplied in the ancillary files. The general three-particle proof
below uses branching instead of checking these intervals individually.

There is a finite theta identity for each remaining interval. With
$A$ as in Proposition~\ref{prop:dual-rs-block-interval}, clear the
inverse of a regular reference evaluation by forming
\[
 A(z)\operatorname{adj}(A(u))A(w)-A(w)\operatorname{adj}(A(u))A(z).
\]
Vanishing for independent $u,z,w$ is equivalent to commutation on
the interval wherever the reference is invertible. Indeed the
constant change of output basis cancels in each ratio and one may
pass from a regular evaluation to the invertible zero mode.

For an interval of size $b$, every product in a fixed entry of this
matrix contains $N(b+1)$ theta factors. In the logarithmic variables
of $Q,t,u,z,w$ the exponent vectors have the same sum and Gram matrix
for every term of that entry. To see the only mixed moment depending
on staircase assignments, suppose that $\alpha+l=\kappa+\delta$ for
an input permutation $\alpha$ of $\nu$ and a staircase permutation $l$.
Then
\[
 2\sum_i\alpha_i l_i
 =\|\kappa+\delta\|^2-\|\nu\|^2-\|\delta\|^2 .
\]
In an adjugate term the output indices consist of the entire interval
with one extra copy of the external output index. The same statement
holds for the input indices. Thus the sum of the displayed mixed
moments is fixed. All moments involving a spectral argument are
fixed by $|\nu|$ and $|\delta|$.

For each fixed interval this gives an exact finite test. Write $M$ for
the common number of theta factors in a term and $G=\sum_v vv^{\mathsf T}$
for the common Gram matrix of their exponent vectors. It suffices to
check the Laurent polynomial identities
\begin{equation}\label{eq:dual-interval-valence}
 [\omega^k]\,\text{(cleared entry)}=0,\qquad
 0\le k\le \left\lfloor\frac{\operatorname{tr}G-M}{12}\right\rfloor .
\end{equation}
Indeed, put $\omega=e^{2\pi i\tau}$ and write the multiplicative
variables as $e^{2\pi i z_j}$. Passing to odd Jacobi theta factors
multiplies every term by the same exponential in $z$ and by
$\omega^{M/8}$ times a unit at the cusp. The common $G$ gives the
same quadratic automorphy factor in every term. If the sum is
nonzero, successively differentiate in each $z_j$ just enough for
its restriction to $z_j=0$ to remain nonzero. The order $k_j$ is at
most $G_{jj}$ by the zero count on the elliptic curve. At each
restriction the lower derivatives vanish identically, so terms from
differentiating the automorphy factor drop out. The final derivative
is a nonzero holomorphic modular form of weight $M/2+\sum_j k_j$
with the odd theta multiplier. Applying the modular valence formula
to its twenty-fourth power, which has trivial multiplier, bounds the
order of the derivative at the cusp by $(M/2+\operatorname{tr}G)/12$. Subtracting $M/8$
gives \eqref{eq:dual-interval-valence}. The all-rank proof below
uses branching to treat all intervals at once.
If the cancellation holds on every connected interval, the block
factorization gives it on every interval. Each matrix entry of a
triangular commutator can be read on the interval between its input
and output. Hence all polynomial blocks commute in that case.
Faithfulness on finite sums of shifts is proved in
Theorem~\ref{thm:dual-ers-rank-three-branch}.

%% file: sections/quantum-dual-two-columns.tex
\subsubsection{Cancellation for arbitrarily long two-column intervals}
\label{sec:dual-two-columns}
There is a family of connected intervals for which all the pole
cancellations follow from a single recursion. Fix the polynomial degree
$d$. The partitions with at most two columns and at most $N$ rows are
\[
 \lambda_k=(2^k,1^{d-2k},0^{N-d+k}),\qquad
 \max(0,d-N)\le k\le\lfloor d/2\rfloor .
\]
They form a lower ideal in dominance order, and that ideal is a chain.

\begin{theorem}\label{thm:dual-two-columns}
For every $N$ and generic $Q,t,\omega$, the normalized particle
Hamiltonians at oval~2 have a joint triangular eigenbasis on the
span of the $m_{\lambda_k}$ in each degree. The eigenvalue of the
normalized current on the vector with leading term $m_{\lambda_m}$
is $d_{\lambda_m}(z)/[z^0]d_{\lambda_m}(z)$. The statement holds
to all orders in $\omega$.
\end{theorem}
\begin{proof}
Use $\Theta=\Theta_\omega$, and put
\[
 A(v)=\frac{\Theta(v)}{\Theta(Qv)},\qquad
 B(v)=\frac{\Theta(Q^2v)}{\Theta(Qv)},\qquad f(v)=B(v)A(tv).
\]
Seek the column with entries $c_l$ for $l\le m$ and $c_m=1$.
In alternant output row $\lambda_k$ put
$L=d-2k$, $s=m-k$, and $v=zt^{N-d+k}$. The rows carrying the
prefix of $k$ twos and the suffix of $N-d+k$ zeros have forced
staircase assignments. Indeed the initial sums there attain their
maxima in both permutations. In the interior the output has $L$ ones.
The permuted staircase differs from the ordered staircase by at most
one in each position, since the input exponents are $0,1,2$.
Thus its permutation consists of disjoint adjacent transpositions.
Each transposition inserts a two and a zero, changes sign, and
multiplies the diagonal theta product by $f(vt^i)$ on the edge
$i$ joining consecutive staircase powers $i,i+1$, numbered locally
from $0$.

Let $M_L(v,U)$ be the sum over matchings of the path with $L$ vertices
of the products of its edge weights $-U f(vt^i)$. An empty path or
one vertex gives $1$. Dividing output row $k$ by its diagonal
$d_{\lambda_k}(z)$ gives
\[
 G_k(v)=\sum_{l=k}^m c_l[U^{l-k}]M_L(v,U).
\]
To obtain a pencil eigenvector we need constants $K_k$ such that
\[
 G_k(v)=K_k R_s^L(v),\qquad
 R_s^L(v)=\prod_{i=0}^{s-1}A(vt^i)
          \prod_{i=L-s}^{L-1}B(vt^i)
          =\frac{d_{\lambda_m}(z)}{d_{\lambda_k}(z)} .
\]
Both sides are elliptic functions in $v$. Both are invariant under
$v\mapsto (Q^2t^{L-1}v)^{-1}$ by theta inversion, which reverses the
path. Their possible poles are simple and lie at $v_j=t^{-j}/Q$,
$0\le j<L$, modulo periods. In the matching sum the two edges incident
to a vertex cannot both occur. It suffices to compare residues for
$j<(L-1)/2$. The possible middle simple pole has zero residue by
invariance under the involution.

We compute residues of a function with respect to $dv/v$. Set
$r=\operatorname{res}_{v=1/Q}f(v)\,dv/v$. At $v_j$ the right and
left incident edges have residues $-Ur$ and $Ur$, respectively.
After omitting these edges the finite weights on the two sides agree
in reverse order, since $f(t^i/Q)=f(t^{-1-i}/Q)$ whenever both sides
are finite. The matching recurrence yields
\[
 \operatorname{res}_{v=v_j} M_L(v,U)\,dv/v
 =-r U^{j+1}\prod_{i=1}^j f(t^i/Q)\,
              M_{L-2j-2}(t^{j+2}/Q,U).
\]
For detail let $P_n^{(a)}$ be the matching polynomial on $n$ vertices
with successive edge weights $-U f(t^{a}/Q),-U f(t^{a+1}/Q),\ldots$.
Use $P_{-1}^{(a)}=0$ and $P_0^{(a)}=P_1^{(a)}=1$. Put $b=L-j-1$.
After division by $-Ur$ the two contributions give
\[
 P_j^{(1)}P_{b-1}^{(2)}-P_{j-1}^{(2)}P_b^{(1)} .
\]
Expanding each first edge by
$P_n^{(a)}=P_{n-1}^{(a+1)}-U f(t^a/Q)P_{n-2}^{(a+2)}$
reduces this difference to the same expression with
$(j,b,a)\mapsto(j-1,b-1,a+1)$, multiplied by $U f(t^a/Q)$.
At $j=0$ only the right incident edge remains. This proves the
residue formula, including the boundary of the path.

Proceed downwards from $c_m=K_m=1$. Write $A_i=A(t^i/Q)$,
$B_i=B(t^i/Q)$ for $i\ne0$. Choose
\[
 \frac{K_k}{K_{k+1}}=Q\frac{A_s}{B_{L-s}},\qquad k<m.
\]
The pole at $v_j$ disappears automatically for $j\ge s$ in the
first half of the path, since $G_k$ uses only powers up to $U^s$.
For $0\le j<s$ the residue formula and the previously obtained
row $k+j+1$ give the required ratio
\[
 \frac{-r\prod_{i=1}^j f(t^i/Q)\,
 R_{s-j-1}^{L-2j-2}(t^{j+2}/Q)}
 {\operatorname{res}_{v=v_j}R_s^L(v)\,dv/v}
 =Q^{j+1}\frac{\prod_{i=s-j}^{s}A_i}
                 {\prod_{i=L-s-j}^{L-s}B_i}
 =\frac{K_k}{K_{k+j+1}}.
\]
For the first equality use $B_i=QA_{-i}$,
$f(t^i/Q)=B_iA_{i+1}$, and
$r=-QA_1\operatorname{res}_{v=1/Q}A(v)\,dv/v$.
For the second apply the displayed recursion $j+1$ times, decreasing
$L$ by two and $s$ by one at each step. All principal parts of
$G_k-K_kR_s^L$ now vanish. Its constant value is canceled by a unique
choice of $c_k$, which enters with coefficient one. This completes
the recursion.

Every output row of the alternant applied to the constructed column
is a constant times $d_{\lambda_m}(z)$. Changing back to monomial
output uses a constant invertible matrix. Taking the zero mode thus
proves the normalized pencil identity. These columns have unit
triangular leading coefficients. The proof applies for $0<|\omega|<1$
at generic parameters, and gives the corresponding formal identity
at $\omega=0$ where the reference zero mode is the identity.
\end{proof}

For $d=N=2m$ the interval from $(1^{2m})$ to $(2^m,0^m)$ has
$m$ covers. Each proper initial sum is strictly larger at its upper
endpoint. Thus its length and number of participating rows grow
without a tensor product splitting. The argument uses the width-two
bound precisely when identifying the staircase permutations with
matchings.

%% file: sections/quantum-dual-two-layer.tex
\paragraph{Connected intervals with two possible first parts.}
There are connected three-row intervals of unbounded length on which the
theta cancellation can be performed uniformly. In the two remaining
variables $x,y$ put $Y=xy$, $Q=q_{\rm s}$, $a=t/Q$, and
$\Theta=\Theta_\omega$. Use the coefficients $b_j$ of
Proposition~\ref{prop:dual-rs-one-row}, with $b_j=0$ for $j<0$, and set
\[
 F_m(x,y)=\sum_{k=0}^m b_k b_{m-k}x^ky^{m-k},\qquad
 A_{ij}(z)=\det_{v=x,y}
       [v^i\Theta(zt^iT_v),\ v^j\Theta(zt^jT_v)]\quad(i>j).
\]
Thus $A_{10}$ includes the two-variable Vandermonde. The one-row
identity gives an alternating polynomial $G_m$, independent of $z$,
such that
\[
 A_{10}(z) F_m=\Theta(z)\Theta(ztQ^m)G_m .
\]

\begin{lemma}\label{lem:dual-rs-missing-column}
There are constants $c_m,e_m$, independent of $z$, for which
\begin{align*}
 A_{20}(z)F_m={}&
 c_m\Theta(z)\Theta(zt^2Q^m)G_{m+1}\\
 &+e_m\Theta(zt)\Theta(ztQ^m)Y G_{m-1}.
\end{align*}
Here
\[
 c_m=\frac{\Theta(Q^{m+1})}{\Theta(aQ^{m+1})},\qquad
 e_m=\frac{\Theta(a^2Q^{m+1})}{\Theta(aQ^{m+1})}.
\]
For $m=0$ the second term is omitted.
\end{lemma}
\begin{proof}
For $u=Q^\beta$, $v=Q^\gamma$, $\beta+\gamma=k+1$, the coefficient
of $x^\beta y^\gamma$ in $G_k$ is
\[
 \Theta(a)b_\beta b_\gamma\,
 \frac{v\Theta(u/v)}{\Theta(au)\Theta(av)}.
\]
Indeed use $b_{\beta-1}/b_\beta=\Theta(u)/\Theta(au)$ in
$A_{10}(z)F_k$. After clearing the two denominators its alternating
theta numerator is
\[
 \Theta(u)\Theta(zau)\Theta(av)\Theta(zv)
 -\Theta(v)\Theta(zav)\Theta(au)\Theta(zu).
\]
Riemann's theta addition formula gives a constant multiple of
$v\Theta(u/v)\Theta(z)\Theta(zauv)$. The remaining factor depends
only on $a$ and equals $\Theta(a)$ by setting $z=1/v$. Since $auv=tQ^k$ this gives the stated coefficient.

Now impose $uv=Q^{m+2}$ and put
\[
 f(u)=\Theta(u)\Theta(u/Q)\Theta(za^2u),\qquad
 g(u)=\Theta(au)\Theta(au/Q)\Theta(zu).
\]
For $\beta+\gamma=m+2$ and $\beta\ne\gamma$, divide the coefficient of
$A_{20}(z)F_m$ by the corresponding coefficient of $G_{m+1}$.
The result is
\[
 \frac{f(u)g(v)-f(v)g(u)}
 {\Theta(a)v\Theta(u/v)\Theta(au/Q)\Theta(av/Q)}.
\]
The factors $b_{\beta-2}/b_\beta$ give this expression also at $\beta=0,1$,
where the negative-index coefficients vanish. Regard it now as a
function of $u$ with $v=Q^{m+2}/u$. Both $f$ and $g$ are sections of
degree three with the same multiplier. The numerator therefore
vanishes whenever $u/v\in\omega^{\mathbb Z}$. Under
$(u,v)\mapsto(\omega u,\omega^{-1}v)$ the numerator and the denominator
both acquire $\omega^{-3}(v/u)^3$. The quotient is elliptic, with at
most two simple poles at $au/Q=1$ and $av/Q=1$ modulo periods.
At generic parameters this space has basis
\[
 1,\qquad
 \frac{\Theta(u)\Theta(v)}{\Theta(au/Q)\Theta(av/Q)} .
\]
The second basis element is $Q$ times the
coefficient ratio of $YG_{m-1}$ to $G_{m+1}$ by the same formula
for $G$. It vanishes on the boundary $\beta\gamma=0$.
At $u=1$ the second element is zero and $f(1)=0$, so the constant
coefficient in this expansion is proportional to
$\Theta(z)\Theta(za^2Q^{m+2})$.
At $u=Q/a$ comparison of residues gives the other coefficient
proportional to $\Theta(zaQ)\Theta(zaQ^{m+1})$, since $g(Q/a)=0$.
Evaluating the remaining factors gives respectively $c_m,e_m$ above,
using $v=Q^{m+2}$ at the first evaluation and $v=aQ^{m+1}$ at the
second. Equal exponents give zero by alternation.
For $m=0$ all nonzero alternating coefficients are on the boundary,
where only the first basis element contributes.
\end{proof}

\begin{proposition}\label{prop:dual-rs-two-layer}
For $M\ge1$ and $L\ge M+3$ the normalized modes commute, at generic
$Q,t$ and to all orders in $\omega$, on the interval in rank three with
endpoints
\[
 (L,M,0),\qquad
 \bigl(L-1,\lceil(M+1)/2\rceil,\lfloor(M+1)/2\rfloor\bigr).
\]
These intervals have strict inequalities at both interior prefix sums
and contain $M+2$ partitions.
\end{proposition}
\begin{proof}
The first part is $L$ or $L-1$, and all two-row tails of the required
sum occur. Since the first part strictly exceeds every tail part,
the two coefficients $f,h$ of $x_1^L,x_1^{L-1}$ give independent
coordinates on the quotient. They range over symmetric polynomials
in $x=x_2,y=x_3$ of degrees $M,M+1$, respectively. Counting tails
gives $\lfloor M/2\rfloor+1+\lfloor(M+1)/2\rfloor+1=M+2$.
The two highest output coefficients of the alternant, in the same order,
are
\begin{align*}
 &\Theta(zQ^Lt^2) A_{10}(z) f,\\
 &\Theta(zQ^{L-1}t^2) A_{10}(z) h-
     \Theta(zQ^Lt) A_{20}(z) f .
\end{align*}
They correspond to powers $L+2,L+1$ of $x_1$ by expansion of the
determinant in its first row. Division by the Vandermonde changes
this output basis by a fixed invertible map. Indeed the leading
coefficient of $\Delta(x_1,x,y)$ is $x-y$ and the next one is
$-(x+y)(x-y)$.

The lower layer alone has the usual rank-two common basis. In the
upper layer choose $f=Y^b F_m$ for $m+2b=M$. Multiplication by
$Y^b$ replaces $z$ by $zQ^b$ in both two-variable minors. The
upper output is therefore a fixed polynomial times the section
\[
 d(z)=\Theta(zQ^L t^2)\Theta(ztQ^{m+b})\Theta(zQ^b).
\]
By the lemma the second output with $h=0$ belongs to the two
alternating lines generated by $Y^bG_{m+1}$ and $Y^{b+1}G_{m-1}$.
In the first line its scalar section, $d(z)$, and the section
obtained there from $h=Y^b F_{m+1}$ all contain $\Theta(zQ^b)$.
In the second line the analogous three sections, using
$h=Y^{b+1}F_{m-1}$, all contain $\Theta(ztQ^{m+b})$.
In either case the three sections have the same multiplier, since
each product of their three theta arguments is $z^3t^3Q^{L+M}$.
On division by the given common factor the degree is two. The
upper and lower diagonal sections have different zero divisors
at generic parameters, as their staircase-two exponents are $L$ and
$L-1$. They span this two-dimensional space. A constant coefficient
of the corresponding summand of $h$ consequently makes the result in
that line proportional to $d(z)$. The two choices are independent,
since the lower rank-two wave basis has independent alternating
outputs (evaluate its invertible zero mode). When $m=0$ only the
first choice is needed. Thus every upper basis vector lifts to a
common eigenvector of the normalized pencil. The lower basis and
these lifts span the interval.
\end{proof}

\subsubsection{Quantum commutativity of the full three-particle pencil}
\label{sec:quantum-dual-three-branch}
The same minor formula permits branching through all powers of the
first variable. We first record the theta cancellation that replaces
the two-dimensional interpolation used above.

\begin{lemma}\label{lem:dual-rs-subset-interpolation}
Choose $V_0,\ldots,V_n$, $U_1,\ldots,U_n$ and $s$ in
$\mathbb C^\times$, and put $U_0=\prod_r V_r/\prod_{i=1}^n U_i$,
$H(v)=\prod_{r=0}^n\Theta(v/V_r)$. For $I\subset\{1,\ldots,n\}$,
$k=|I|$, set
\[
 W_I=s^{k(k+1)/2}\prod_{i\in I}\frac{H(U_i)}{H(sU_i)}
            \prod_{i\in I,j\notin I}\frac{\Theta(sU_i/U_j)}{\Theta(U_i/U_j)} .
\]
At regular parameters the section below belongs to the
line spanned by $\prod_{r=0}^n\Theta(zV_r)$.
\[
 \sum_I(-1)^{|I|} W_I\,
 \Theta(zU_0s^{-|I|})
 \prod_{i\in I}\Theta(zsU_i)\prod_{i\notin I}\Theta(zU_i).
\]
\end{lemma}
\begin{proof}
Take a basis $\phi$ of the degree-$(n+1)$ theta space containing $H$
as its first member. Use as rows $\phi(U_i)-H(U_i)\phi(sU_i)/H(sU_i)$,
followed by $\phi(1/z)$. Expansion in the first column gives a constant
times $H(1/z)$. Alternatively expand multilinearly in the rows and
apply the elliptic alternant formula
\[
 \det[\phi_j(v_i)]\ \propto\ 
 \Theta\!\left(\prod_i v_i/\prod_r V_r\right)
 \prod_{i<j}v_j\Theta(v_i/v_j).
\]
A shifted pair within $I$ contributes $s$ and a mixed pair contributes
$\Theta(sU_i/U_j)/\Theta(U_i/U_j)$ with $i\in I$. Inverting the
first theta argument contributes $s^{|I|}$. The factors from the
last row supply the displayed $z$ dependence, with a common power
$z^{-(n+1)}$ on both sides. This proves the assertion including the
case of a zero proportionality constant.
\end{proof}

\begin{theorem}\label{thm:dual-ers-rank-three-branch}
For three particles and generic $Q,t$ the left-normalized quantum
Hamiltonians of oval~2 commute to every order in $\omega$. In each
polynomial degree there is a monic triangular joint basis indexed by
partitions $\lambda$ with at most three parts, with eigenvalue
$d_\lambda(z)/[z^0]d_\lambda(z)$ for the normalized current.
\end{theorem}
\begin{proof}
Fix a partition $(L,a_1,b)$ in three parts. Write $s=t/Q$ and use
the $F_m,G_m$ of Lemma~\ref{lem:dual-rs-missing-column}. For each
interlacing pair $L\ge A\ge a_1\ge B\ge b$, set
\begin{align*}
 C(A,B)={}&
 \frac{b_{L-A} b_{A-a_1} b_{a_1-B} b_{B-b}}
      {b_{L-a_1} b_{a_1-b} b_{A-B}}\,
 \frac{f(tQ^{A-B}) f(tQ^{L-b})}
      {f(tQ^{L-B}) f(tQ^{A-b})},\qquad
 \frac{f(Qv)}{f(v)}=\frac{\Theta(Qv)}{\Theta(tv)} .
\end{align*}
Only ratios of $f$ along a single $Q$-orbit occur. The formula uses
finite products, with zero coefficient outside the interlacing rectangle.
Let $d=L+a_1+b$. Consider the homogeneous polynomial
\[
 P=\sum_{A,B} C(A,B) x_1^{d-A-B}Y^B F_{A-B}(x_2,x_3).
\]
We first work before symmetrization. Expand $\Delta D(z)P$ in its
first row. For each fixed power of $x_1$, use alternating output
vectors $Y^B G_{A-B}$ in the other two variables.
The coefficient of $x_1^{d-A-B+2}Y^B G_{A-B}$ receives contributions
from precisely the four possible predecessors
$(A,B),(A-1,B),(A,B-1),(A-1,B-1)$, with any absent term zero.
Indeed the three first-row column choices give $A_{10},-A_{20},A_{21}$
in the remaining two rows, and $A_{21}(z)=Y A_{10}(zt)$.
The two terms of the middle minor are given by the lemma.

Put $U_1=tQ^A$, $U_2=Q^B$ and
$(V_0,V_1,V_2)=(t^2Q^L,tQ^{a_1},Q^b)$. Relative to the coefficient
$C(A,B)$, the four unsigned weights in that order are
\[
 1,\qquad c_{A-B-1}\frac{C(A-1,B)}{C(A,B)},\qquad
 e_{A-B+1}\frac{C(A,B-1)}{C(A,B)},\qquad
 \frac{C(A-1,B-1)}{C(A,B)} .
\]
They equal $W_\varnothing,W_{\{1\}},W_{\{2\}},W_{\{1,2\}}$ of
Lemma~\ref{lem:dual-rs-subset-interpolation}. This follows by cancelling
adjacent $b$ and $f$ factors, using theta inversion for factors with
argument $V_r/U_i$. For example the first nontrivial weight is
\[
 \frac{\Theta(tQ^{L-A})\Theta(Q^{A-a_1})
       \Theta(t^2 Q^{A-B-1})\Theta(tQ^{A-b})}
      {\Theta(Q^{L-A+1})\Theta(tQ^{A-a_1-1})
       \Theta(tQ^{A-B})\Theta(t^2 Q^{A-b-1})}.
\]
The theta factor from the first variable in the term $I$ is
$\Theta(zU_0 s^{-|I|})$. In the tails a moved index replaces $U_i$
by $s U_i$. The interpolation identity therefore gives the same
spectral factor $\prod_r\Theta(zV_r)$ for every output coefficient.

For an output on the enlarged rectangle let $J$ consist of the indices
at their upper walls $A=L+1$ or $B=a_1+1$. The predecessor obtained
by decreasing exactly these coordinates is always present for
$A\ge B$. Divide the subset identity by $W_J$ before setting
$sU_1=V_0$ or $sU_2=V_1$ at these walls, perturbing the two $V$
parameters independently if necessary. Only terms with $I\supset J$
survive. For these terms, the ratio to the base predecessor is given
by the same cancellations of adjacent $b$ and $f$ factors, now
along the coordinates outside $J$. At lower walls $A=a_1$ or $B=b$
the corresponding $H(U_i)$ vanishes, suppressing unavailable
predecessors. The only conflicting lower and upper conditions on a
single $V_r$ would be $A=a_1$, $B=a_1+1$, excluded by $A\ge B$.
In particular, if $A=B$ while a predecessor exists then $A=B=a_1$
or $a_1+1$. In the first case the lower wall forbids decreasing
$A$ alone, and in the second the upper wall requires decreasing $B$.
No $F_{-1}$ term is used. Outside the enlarged rectangle every
contribution is zero. This argument also covers rectangles of width
or height zero.

Thus $D(z)P$ is the fixed spectral section times a rational function
independent of $z$. Since $D(z)$ is permutation equivariant, averaging
$P$ over all permutations gives the same pencil identity for a
symmetric polynomial. All its monomials are dominated by $(L,a_1,b)$:
each individual exponent is at most $L$, each is at least $b$, and
their total is $d$. Its coefficient at that partition is generically
nonzero. For example at $\omega=0$, $0<Q,t<1$, all interlacing
coefficients and all $b_j$ are positive. The term $(A,B)=(a_1,b)$
already contains the required monomial. The symmetric waves
consequently form a triangular basis in each degree. In fact $P$ itself
is symmetric. For a nonzero polynomial input with this scalar pencil,
let $x^\alpha$ be its lexicographically largest monomial. In the
alternant its largest output exponent is uniquely $\alpha+\delta$,
where $\delta=(2,1,0)$. Its coefficient is a nonzero constant times
$\prod_i\Theta(zt^{\delta_i}Q^{\alpha_i})$. Proportionality to the
given scalar section forces $\alpha=(L,a_1,b)$ at generic parameters because
the ordered staircase powers distinguish all zero factors. Canceling
the leading coefficient proves that the space of polynomial inputs
for this section is at most one-dimensional. It contains both $P$ and
its nonzero symmetric average, hence $P$ is symmetric. Taking the
zero mode proves commutativity there. A finite sum of shifts with
rational coefficients which kills all symmetric polynomials vanishes. Indeed, at a generic point the distinct shifted unordered configurations can
be separated by interpolation in the elementary symmetric functions.
Apply this at each degree in $\omega$ to obtain the asserted difference
operator identity.
\end{proof}

%% file: sections/quantum-dual-branch-induction.tex
\subsubsection{Branching from the omitted-column identities}
Write $s=t/Q$ and $\Theta=\Theta_\omega$. For a tail of $n$ particles
let $A_n^{\widehat j}(z)$ be the alternant with columns of powers
$n,n-1,\ldots,0$ and power $j$ omitted. Thus $A_n^{\widehat n}(z)$
is the ordinary $n$-particle alternant. Suppose that $P_\mu$ is a
monic triangular symmetric wave in $n$ particles, and write
\[
 A_n^{\widehat n}(z)P_\mu
 =\prod_{i=1}^n\Theta(zu_i)\,G_\mu,\qquad
 u_i=t^{n-i}Q^{\mu_i}.
\]
Here $G_\mu$ is its fixed alternating output. The precise additional
identity needed for the induction, with $e_I=\sum_{i\in I}e_i$, is
\begin{align}
 A_n^{\widehat j}(z)P_\mu
 &=\sum_{\substack{|I|=n-j\\\mu+e_I\text{ a partition}}}
    \left(\prod_{i<l,\ i\notin I,\ l\in I}\psi(u_i/u_l)\right)
    \prod_{i\in I}\Theta(ztu_i)\prod_{i\notin I}\Theta(zu_i)
       \,G_{\mu+e_I},\notag\\
 \psi(v)&=\frac{\Theta(sv)\Theta(v/t)}{\Theta(v)\Theta(v/Q)} .
 \label{eq:dual-ers-omitted-pieri}
\end{align}
For $n=2$ this is Lemma~\ref{lem:dual-rs-missing-column} after dividing
$F_m$ by its leading coefficient $b_m$ and applying central shifts.
In higher rank the ordinary commuting pencil determines the case $j=n$.
It does not directly give \eqref{eq:dual-ers-omitted-pieri} for the
interior column powers.

\begin{proposition}\label{prop:dual-ers-conditional-branch}
Suppose a monic triangular symmetric basis in $n$ particles satisfies
\eqref{eq:dual-ers-omitted-pieri} for all $0\le j\le n$. Then the
interlacing formula below gives a monic triangular symmetric basis
in $n+1$ particles satisfying the ordinary alternant identity
\[
 A_{n+1}^{\widehat{n+1}}(z)P_\lambda
 =\prod_{i=1}^{n+1}\Theta(zt^{n+1-i}Q^{\lambda_i})\,G_\lambda
\]
with $G_\lambda$ independent of $z$. In particular the normalized quantum
Hamiltonians in $n+1$ particles commute at generic coupling to every
order in $\omega$.
\end{proposition}
\begin{proof}
Given a partition $\lambda$ of length at most $n+1$, set
$V_i=t^{n+1-i}Q^{\lambda_i}$. For each interlacing partition $\nu$,
$\lambda_i\ge\nu_i\ge\lambda_{i+1}$, put $U_i=t^{n-i}Q^{\nu_i}$ and
\[
 C(\lambda,\nu)=
 \prod_{1\le i\le j\le n}
 \frac{f(U_i/U_j) f(V_i/(tV_{j+1}))}
      {f(V_i/(tU_j)) f(U_i/V_{j+1})},\qquad
 \frac{f(Qv)}{f(v)}=\frac{\Theta(Qv)}{\Theta(tv)} .
\]
Each four-factor ratio is evaluated on the single orbit
$t^{j-i}Q^{\mathbb Z}$, so the arbitrary initial values of $f$ cancel.
Set $C$ to zero outside interlacing. Define
\[
 P_\lambda(x_1,\ldots,x_{n+1})=\sum_\nu
 C(\lambda,\nu)x_1^{|\lambda|-|\nu|}P_\nu(x_2,\ldots,x_{n+1}).
\]

Label an output by $\nu$, using the alternating vector $G_\nu$ in
the last $n$ variables. In the first-row expansion its predecessors are
$\nu-e_I$. Deleting column $n-|I|$ has sign $(-1)^{|I|}$.
Its power of $x_1$, including the wave, is
$|\lambda|-|\nu|+n$ independently of $I$.
The theta section contributed by this term is
\[
 \Theta(zU_0s^{-|I|})\prod_{i\in I}\Theta(zsU_i)\prod_{i\notin I}\Theta(zU_i),
 \qquad U_0=\frac{\prod_{r=1}^{n+1} V_r}{\prod_{i=1}^n U_i}.
\]
We check its coefficient. At an interior output divide by the
unshifted coefficient $C(\lambda,\nu)$. In
$C(\lambda,\nu-e_I)/C(\lambda,\nu)$ the denominator
factors belonging to a shifted index $j$ give
\[
 s^j\prod_{r=1}^{n+1}\frac{\Theta(U_j/V_r)}{\Theta(sU_j/V_r)} .
\]
Indeed the $j$ factors with $r\le j$ initially have inverted
arguments, each giving $s$ by theta inversion. Now consider a pair
$i<j$, $v=U_i/U_j$, in the numerator factors $f(U_i/U_j)$.
Shifting only $i$ gives $\Theta(sv)/\Theta(v)$.
Shifting only $j$ gives $\Theta(Qv)/\Theta(tv)$, and the multiplier
in \eqref{eq:dual-ers-omitted-pieri}, evaluated at the predecessor,
is $\psi(Qv)$. Their product is
$s^{-1}\Theta(s/v)/\Theta(1/v)$. If both or neither index is shifted
the factor is one. Thus the full scalar is precisely $W_I$ of
Lemma~\ref{lem:dual-rs-subset-interpolation}, including its power
of $s$, since
\[
 \sum_{j\in I}j-\#\{(i,j):i<j,\ i\notin I,\ j\in I\}
   =|I|(|I|+1)/2.
\]
In particular this verifies the weights for simultaneous shifts of
any size, including their mutual pair contributions.

Only outputs with $\lambda_{i+1}\le\nu_i\le\lambda_i+1$ can occur.
At an upper wall $\nu_i=\lambda_i+1$ membership of $i$ in $I$
is mandatory. Divide the subset identity by $W_J$ for the set $J$
of mandatory indices before taking $sU_i=V_i$ for $i\in J$.
Relative to this valid base predecessor the surviving ratios are the
same cancellations along the remaining coordinates. Lower walls
$U_i=V_{i+1}$ forbid decreasing $i$. A conflicting lower and upper
condition on the same $V_{i+1}$ would violate the ordering
$\nu_i\ge\nu_{i+1}$. The wall rules also guarantee that the retained
predecessors are partitions. Indeed a tied pair
$\nu_i=\nu_{i+1}$ can only lie at $\lambda_{i+1}$ or
$\lambda_{i+1}+1$. In the first case decreasing just $i$ violates a
lower wall and in the second it violates an upper wall. Thus no
forbidden predecessor enters the interpolation formula.

Lemma~\ref{lem:dual-rs-subset-interpolation} now supplies
the common factor $\prod_r\Theta(zV_r)$ for every output, with the
remaining coefficient independent of $z$.

\emph{Triangularity and symmetry.}
Every monomial of the branch is dominated by $\lambda$ since the sum of any $k$ tail
exponents is at most $\sum_{i\le k}\nu_i\le\sum_{i\le k}\lambda_i$.
If the first coordinate is included, the complementary $n+1-k$ tail
exponents sum to at least the sum of the last $n+1-k$ parts of
$\nu$, hence at least the corresponding sum for $\lambda$.
For the coefficient of the top partition, a term can occur only
when removing the first coordinate of a permutation of $\lambda$
leaves precisely the tail partition $\nu$. To see this,
if the removed part is $\lambda_j$, interlacing bounds
$\nu_i\le\lambda_i$ for $i<j$ and $\nu_i\ge\lambda_{i+1}$ for
$i\ge j$. The largest $j-1$ remaining exponents attain their upper
bound, so the first $j-1$ entries of $\nu$ are $\lambda_i$.
The remaining sum then forces equality in all the lower bounds.
The relevant coefficients of the monic tail waves are therefore one.
The branching coefficient is also one. In each factor of $C$ indexed
by $a\le b$, either $a<j$ and $U_a=V_a/t$, or $b\ge j$ and
$U_b=V_{b+1}$. In either case the four factors cancel. Thus every
permutation of $\lambda$ occurs with coefficient one.

For completeness, apply the uniqueness argument of
Theorem~\ref{thm:dual-ers-rank-three-branch} before imposing symmetry.
If $x^\alpha$ is the lexicographically largest monomial of a nonzero
polynomial solving the ordinary identity, the largest output has exponent
$\alpha+\delta$ for $\delta=(n,n-1,\ldots,0)$. Only the ordered
staircase contributes to it. Its coefficient is proportional to
$\prod_i\Theta(zt^{\delta_i}Q^{\alpha_i})$, so equality of the zero
divisors at generic parameters forces $\alpha=\lambda$. Subtracting
two solutions with the same leading coefficient gives zero. Permuting
the variables preserves the pencil and the coefficient at $x^\lambda$,
hence fixes the branch. These symmetric polynomials form a monic
triangular basis in each degree. Taking the zero mode and interpolating
at the shifted configurations as in
Theorem~\ref{thm:dual-ers-rank-three-branch} proves the commutator
identity.
\end{proof}

%% file: sections/quantum-dual-pieri.tex
\subsubsection{Pieri branching in arbitrary rank}
\label{sec:dual-all-rank-pieri}

Proposition~\ref{prop:dual-ers-conditional-branch} constructs the
ordinary alternant in the next rank. To close the induction we need
all its omitted columns. A single row relation gives them at once.
After branching, the coefficient of each tail in this relation is
a theta determinant with a zero column.

\begin{theorem}\label{thm:dual-all-rank-pieri}
For every $n\geq 1$ and generic $Q,t$, the interlacing formula of
Proposition~\ref{prop:dual-ers-conditional-branch} gives a monic
symmetric polynomial $P_\mu$ for each partition of length at most $n$.
It satisfies \eqref{eq:dual-ers-omitted-pieri} for every omitted
column, identically in $\omega$. In particular, the left-normalized
quantum Hamiltonians $D_0^{-1}D_r$ of oval~2 commute as difference
operators to every order in $\omega$. In each homogeneous degree the
$P_\mu$ form a joint basis. The normalized current has eigenvalue
\[
 \frac{d_\mu(z)}{[z^0]d_\mu(z)},\qquad
 d_\mu(z)=\prod_{i=1}^n\Theta(zV_i),\qquad V_i=t^{n-i}Q^{\mu_i}.
\]
\end{theorem}

\begin{proof}
In one particle $P_{(m)}=G_{(m)}=x_1^m$. The two columns act on it
with scalar factors $\Theta(zQ^m)$ and $\Theta(ztQ^m)$, with outputs
$x_1^m$ and $x_1^{m+1}$, respectively. Suppose the Pieri rule holds
in $n-1$ particles. Proposition~\ref{prop:dual-ers-conditional-branch}
constructs the symmetric monic branching waves in $n$ particles and
gives the ordinary identity
$A_n^{\widehat n}(z)P_\mu=d_\mu(z)G_\mu$. We now recover all its
omitted-column partners in these same $n$ particles.

\emph{A relation in a single row.}
For $I\subset\{1,\ldots,n\}$ write $W_I(V)$ for the product of the
$\psi$ factors in \eqref{eq:dual-ers-omitted-pieri}. Define on the
monic basis
\begin{align*}
 b_I(\mu;z)&=W_I(V)\prod_{i\in I}
             \frac{\Theta(ztV_i)}{\Theta(zQV_i)},\\
 B_r(z)P_\mu&=\sum_{\substack{|I|=r\\\mu+e_I\text{ a partition}}}
                    b_I(\mu;z)P_{\mu+e_I},\qquad B_0(z)=1 .
\end{align*}
The spectral denominator is the factor at the raised weight.
For each row $a$ the following identity holds in the particle
variables and is meromorphic in $z$.
\begin{equation}\label{eq:dual-pieri-row}
 \sum_{r=0}^n(-1)^r x_a^{n-r}\Theta(zt^{n-r}T_a)\,
                  B_r(z)P_\mu=0 .
\end{equation}
The symmetry proved by triangular uniqueness in
Proposition~\ref{prop:dual-ers-conditional-branch} reduces the proof
to $a=1$.
Branch $P_{\mu+e_I}$ in $x_1$ and fix a tail partition $\nu$.
The common monomial in $x_1$ is $x_1^{|\mu|-|\nu|+n}$, and the
shift on the branched wave supplies the factor
$\Theta(zt^n Q^{|\mu|-|\nu|}s^{-r})$, where $s=t/Q$.
It suffices to show that its signed sum with the branching weights
vanishes for each $\nu$.

Write $U_b=t^{n-1-b}Q^{\nu_b}$ for $1\le b<n$. Before specializing
these characters, regard the product for the branching coefficient
as a meromorphic function $C(V,U)$ of the two lists, with $n$ top
and $n-1$ bottom entries. Raising $I$ in the top list multiplies
exactly those $V_i$ by $Q$. The recurrence for $f$ gives
\begin{equation}\label{eq:dual-pieri-top-ratio}
 W_I(V)\frac{C(Q^{e_I}V,U)}{C(V,U)}
 =s^{-\binom r2}
  \prod_{\substack{i\in I\\ j\notin I}}
   \frac{\Theta(V_i/(sV_j))}{\Theta(V_i/V_j)}
  \prod_{\substack{i\in I\\1\le b<n}}
   \frac{\Theta(V_i/U_b)}{\Theta(V_i/(sU_b))}.
\end{equation}
Indeed, for an ordered top pair $i<j$, only raising $i$ gives
$\Theta(V_i/(sV_j))/\Theta(V_i/V_j)$. Only raising $j$ also
inserts $\psi(V_i/V_j)$ and gives the same ratio with $i,j$
interchanged, times $s$. Raising both or neither contributes one.
For a raised $i$ the mixed ratio has an additional $s^{-1}$ for
each $b<i$ by theta inversion. The total exponent is
$\#\{(j,i):j<i,\ j\notin I,\ i\in I\}-\sum_{i\in I}(i-1)
=-\binom r2$.

\emph{The vanishing theta determinant.}
Append $U_n=(zt)^{-1}$ and put
\[
 H(v)=\prod_{b=1}^n\Theta(v/U_b),\qquad
 L=\frac{\prod_{i=1}^nV_i}{\prod_{b=1}^nU_b}.
\]
The last factor in $H(V_i)/H(V_i/s)$ is precisely
$\Theta(ztV_i)/\Theta(zQV_i)$, and on partition characters
$L=zt^nQ^{|\mu|-|\nu|}$. Since $\Theta(\omega v)=-v^{-1}\Theta(v)$,
$H$ belongs to the degree-$n$ theta space with multiplier
\[
 \phi(\omega v)=(-1)^n v^{-n}\Bigl(\prod_{b=1}^n U_b\Bigr)\phi(v).
\]
Complete $H$ to a basis $\phi_1=H,\phi_2,\ldots,\phi_n$ of this space.
Taking row differences makes the first column zero.
\[
 \det_{1\le i,j\le n}\!
 \left[\phi_j(V_i)-\frac{H(V_i)}{H(V_i/s)}\phi_j(V_i/s)\right]=0 .
\]
Expand in the rows and use the elliptic alternant formula of
Lemma~\ref{lem:dual-rs-subset-interpolation}. Divide out the common
theta Vandermonde $\prod_{i<j}V_j\Theta(V_i/V_j)$ and its nonzero
basis constant. Shifting the rows in $I$ replaces the first theta
factor by $\Theta(Ls^{-r})$. Each pair of shifted rows contributes
$s^{-1}$ and each mixed pair gives the first product in
\eqref{eq:dual-pieri-top-ratio}. Consequently
\[
 0=\sum_{I\subset\{1,\ldots,n\}}(-1)^r\Theta(Ls^{-r})s^{-\binom r2}
   \prod_{\substack{i\in I\\j\notin I}}
     \frac{\Theta(V_i/(sV_j))}{\Theta(V_i/V_j)}
   \prod_{i\in I}\frac{H(V_i)}{H(V_i/s)},\qquad r=|I|.
\]
By \eqref{eq:dual-pieri-top-ratio}, multiplying this identity by
the original $C(V,U)$ (using only $U_1,\ldots,U_{n-1}$ in $C$)
restores exactly the undivided branch coefficients.

\emph{Interlacing at equal parts.}
This last multiplication must precede evaluation on partitions because
$\nu$ can interlace a raised weight without interlacing $\mu$.
To justify specialization, use
$f(v)=\Gamma(Qv;Q,\omega)/\Gamma(tv;Q,\omega)$ first for
$|Q|,|\omega|<1$. At generic parameters $f(Q^k)$ has a simple
pole for $k<0$ and is finite and nonzero for $k\geq0$.
The values $f(t^jQ^k)$ for $j>0$ are regular and nonzero.
For a partition $\mu'=\mu+e_I$ the only mixed reciprocal factors
that can vanish are, for $1\le a<n$,
\[
 \frac{1}{f(Q^{\mu'_a-\nu_a})},\qquad
 \frac{1}{f(Q^{\nu_a-\mu'_{a+1}})} .
\]
They impose exactly $\mu'_a\ge\nu_a\ge\mu'_{a+1}$. If the raised
weight fails to be a partition, it has an adjacent inversion
$\mu_a=\mu_{a+1}$ with $a\notin I$ and $a+1\in I$. The top
numerator $f(V_a/(tQV_{a+1}))$ has a simple pole there, canceled
on that divisor by $\Theta(V_a/(tV_{a+1}))$ in its $\psi$ factor.
These are all possible top poles, separately canceled for every such
pair. At an inverted pair the two mixed inequalities are incompatible,
so at least one reciprocal still vanishes after the pole is removed.
Thus precisely the allowed branching terms can survive. The determinant
identity proves \eqref{eq:dual-pieri-row} on the walls as well.
On each allowed lattice term the branching coefficients are finite
products of theta ratios. The identity therefore continues
meromorphically and holds coefficientwise at $\omega=0$.

\emph{Recovering the minors.}
Fix an omitted power $h<n$. Multiply the row identity for $a$ on the
left by $(-1)^{a+1}$ times the minor in the other rows with decreasing
powers $\{0,\ldots,n-1\}\setminus\{h\}$, and sum over $a$.
Entries in different rows commute. Each repeated column therefore
has zero alternant, with the operator $B_r$ still on the right.
Only the column of power $n$ and the column of power $h$ remain.
Moving the latter into decreasing order has sign $(-1)^{n-1-h}$,
which combines with $(-1)^{n-h}$ from the row relation to give
\begin{equation}\label{eq:dual-pieri-cofactor}
 A_n^{\widehat h}(z)P_\mu
   =A_n^{\widehat n}(z) B_{n-h}(z)P_\mu .
\end{equation}
On each raised wave the ordinary alternant supplies
$d_{\mu+e_I}(z)G_{\mu+e_I}$. Its factors $\Theta(zQV_i)$ for $i\in I$
cancel the denominators in $b_I$, giving exactly
\eqref{eq:dual-ers-omitted-pieri}. This completes the induction.

\emph{From the pencil to the operators.}
Dividing the ordinary identity by $\Delta$ and taking its zero mode
gives
\[
 D(z)P_\mu=d_\mu(z)\frac{G_\mu}{\Delta},\qquad
 D_0P_\mu=([z^0]d_\mu(z))\frac{G_\mu}{\Delta}.
\]
Both $D_0$ and $[z^0]d_\mu(z)$ have constant term one in $\omega$.
Left normalization therefore gives the claimed eigenvalue and the
commutators vanish on every symmetric polynomial. Each coefficient
of a commutator in $\omega$ is a finite sum of shifts, since the same
is true of the current and of the formal inverse of $D_0$.
At a generic point the shifted configurations have distinct images
in the symmetric quotient. Interpolation in the elementary symmetric
functions isolates each coefficient of a shift. This proves the
identity of difference operators.
\end{proof}

%% file: sections/quantum-dual-interior-minors.tex
\subsubsection{The two interior minors and the four-particle pencil}
\label{sec:dual-gl3-minors}
\begin{corollary}\label{thm:dual-gl3-interior-minors}
For $n=3$ both interior identities in \eqref{eq:dual-ers-omitted-pieri}
hold for every partition at generic $Q,t$, identically in $\omega$.
They give a monic joint eigenbasis for the four-particle pencil in each
polynomial degree.
\end{corollary}
\begin{proof}
Take $n=3$, $j=1,2$ in Theorem~\ref{thm:dual-all-rank-pieri}.
The outside columns correspond to the ordinary alternant and its
common shift. Proposition~\ref{prop:dual-ers-conditional-branch}
now gives the four-particle assertion.
\end{proof}

\paragraph{Complement and evaluation at a spectral zero.}
In rank $n$ put $X_0=\prod_a x_a$, choose $K\ge\mu_1$ and set
$\mu^c_i=K-\mu_{n+1-i}$. On the monic joint waves and their alternating
outputs of Theorem~\ref{thm:dual-all-rank-pieri}, inversion gives
\[
 P_{\mu^c}(x)=X_0^K P_\mu(x^{-1}),\qquad
 G_{\mu^c}(x)=(-1)^{\binom n2}X_0^{K+n-1}G_\mu(x^{-1}).
\]
Indeed reversal of the ordinary staircase columns and theta inversion
give the ordinary eigenvalue identity, and the leading monomial fixes
the scalar by uniqueness. For the extended columns $0,\ldots,n$ the
same calculation replaces each column power $h$ by $n-h$ and $z$ by
$(zt^nQ^K)^{-1}$. On a homogeneous input, theta inversion supplies
the common factor $(-z)^n t^{\sum h}Q^{|\mu^c|}$.
An added strip $I$ goes to the reversal of its complement, since the
output partition $\mu+e_I$ uses the rectangle of width $K+1$.
Every ordered pair in its Pieri weight is reversed and interchanged,
with its ratio of spectral characters unchanged. This proves the
equivalence of the identities for strips of sizes $r$ and $n-r$,
including the admissibility conditions. In three particles this
identifies the two interior cases.

For three particles write $V_i=t^{3-i}Q^{\mu_i}$. Denote the alternant
with descending column powers $h_1,h_2,h_3$ by $A_{h_1h_2h_3}$.
The one-box identity is equivalent to the three equations
\begin{equation}\label{eq:dual-minor-three-evaluations}
 A_{310}(V_i^{-1})P_\mu
 =
 \frac{\Theta(t)}{\Theta(Q)}
 \prod_{j<i}\psi(V_j/V_i)\,
 A_{210}(V_i^{-1})P_{\mu+e_i},\qquad 1\le i\le3 .
\end{equation}
The right side means zero if the box is inadmissible. At $z=1/V_i$
only that box can survive in \eqref{eq:dual-ers-omitted-pieri}.
The ratio of its theta section to the unshifted alternant section
of the new partition is $\Theta(t)/\Theta(Q)$. Conversely the
difference has degree three and Abel product $1/(t\prod_i V_i)$.
The three distinct points $1/V_i$ have product $1/\prod_i V_i$.
At generic $t$ the evaluation map on this space is injective.

\input{sections/dual-minor-pair-expansion}

Even at $\omega=0$, the coefficient
of $YG_1$ in $A_{30}(z)F_1$ need not vanish at $z=t^{-1}$.
In fact the coefficients of $x^4$ and $x^3y$ give this coefficient as
\[
 (1-zt^3)(1-zQ)
 -\left(\frac{b_1 b_2}{b_3}-1\right)(1-zt^3Q)(1-z).
\]
Here $G_3=(x-y)F_3$ and $G_1=(x-y)F_1$ at $\omega=0$.
At $z=t^{-1}$ this coefficient simplifies to
\[
 \frac{(t-Q)^2(1-t)(1+Qt)}{t(1-Q^2t)} ,
\]
which is generically nonzero. Thus assigning a separate factor $\Theta(zt)$ to this middle
contribution already fails on the trigonometric boundary.

\paragraph{A three-particle minor with an extra power.}
The same row relation determines a minor whose first column lies
outside the staircase. Use \eqref{eq:dual-pieri-row}
at $tz$ and multiply its $a$th row by $x_a$. This increases every
column power by one and restores the argument $z$. Taking the cofactors
of powers $(1,0)$ gives, on the branching basis,
\begin{align}
 A_{410}(z)
   &= A_{310}(z)B_1(tz)-A_{210}(z)B_2(tz)\notag\\
   &= A_{210}(z)\bigl(B_1(z)B_1(tz)-B_2(tz)\bigr).
 \label{eq:dual-minor-410}
\end{align}
Thus the coefficient of $G_\sigma$ in $A_{410}(z)P_\mu$ is
$d_\sigma(z)$ times the sum of
$b_{\{i\}}(\mu;tz)b_{\{j\}}(\mu+e_i;z)$ over admissible paths
$\mu\to\mu+e_i\to\sigma=\mu+e_i+e_j$, less
$b_I(\mu;tz)$ if $\sigma=\mu+e_I$ for a two-element set $I$.
In particular, two boxes in one row are allowed. At $t=Q$ the formula
reduces to $e_1^2-e_2=h_2$ on Schur polynomials.

%% file: sections/dual-minor-pair-expansion.tex
\paragraph{The two-variable minor with column powers three and zero.}
Use $F_m,G_m,Y,b_m,c_m,e_m$ from
Lemma~\ref{lem:dual-rs-missing-column}, with $s=t/Q$.
For every $m\ge0$ one has
\begin{align}
 A_{30}(z)F_m={}&
 c_m c_{m+1}\Theta(z)\Theta(zt^3Q^m)G_{m+2}
 + M_m(z)\,Y G_m \notag\\
 &+e_m e_{m-1}\Theta(zt^2)\Theta(ztQ^m)Y^2G_{m-2},
 \label{eq:dual-rs-a30-minor}\\
 M_m(z)={}&
 b_1\frac{\Theta(Q^m)}{\Theta(sQ^m)}
       \Theta(zQ)\Theta(zt^3Q^{m-1})\notag\\
 &-b_1 Q\frac{\Theta(s)\Theta(Q^{m+1})}
                   {\Theta(sQ)\Theta(sQ^{m+2})}
       \Theta(z)\Theta(zt^3Q^m).\notag
\end{align}
The last summand in \eqref{eq:dual-rs-a30-minor} is omitted for
$m=0,1$. The first summand of $M_0$ vanishes.

\begin{proof}
For the coefficient of $x^\beta y^\gamma$, put $u=Q^\beta$,
$v=Q^\gamma$, so $uv=Q^{m+3}$. Divide the coefficient by that of
$G_{m+2}$ when $\beta\ne\gamma$. With
$B(u)=\prod_{h=0}^2\Theta(u/Q^h)/\Theta(su/Q^h)$ the quotient is
\[
 L(u,v)=\frac{\Theta(su)\Theta(sv)}
                   {\Theta(s)v\Theta(u/v)}
 \left[B(u)\Theta(zs^3u)\Theta(zv)
      -B(v)\Theta(zs^3v)\Theta(zu)\right].
\]
This expression includes the polynomial boundaries, since $B(Q^j)=0$
for $j=0,1,2$. It is symmetric in $u,v$ and elliptic under
$(u,v)\mapsto(\omega u,v/\omega)$. To see the removable zeros of
$\Theta(u/v)$, clear the denominators of $B$ in the numerator.
The result is an alternant of two sections of degree four in a
single variable. Their theta arguments have the same product,
$zs^3/Q^3$, after omitting the common fourth power of the variable.
It therefore vanishes along $u/v\in\omega^{\mathbb Z}$.
The only possible poles are simple and occur when either $u$ or $v$
is $Q/s$ or $Q^2/s$ on the elliptic curve.

The coefficients of $Y^jG_{m+2-2j}$ relative to $G_{m+2}$ are
\[
 K_j(u,v)=Q^{-j}\prod_{h=0}^{j-1}
 \frac{\Theta(u/Q^h)\Theta(v/Q^h)}
      {\Theta(su/Q^{h+1})\Theta(sv/Q^{h+1})},
 \qquad 0\le j\le2 .
\]
The three functions span the symmetric elliptic functions with these
allowed poles. Indeed subtracting a multiple of $K_2$ removes the
second pair of poles, and then a multiple of $K_1$ removes the first.
The remaining function is constant. Consequently the polynomial
identity has only the three indicated terms. When $m=0,1$, every
unequal pair $\beta,\gamma\ge0$ of sum $m+3$ has its smaller
entry at most one. On these pairs $K_2$ vanishes. Equal exponents
give zero by alternation.

At the leading monomial $x^{m+3}$ the quotient is
$(b_m/b_{m+2})\Theta(z)\Theta(zt^3Q^m)$ and
$b_m/b_{m+2}=c_m c_{m+1}$. At $x^{m+2}y$ the left side has
coefficient $b_{m-1}b_1\Theta(zQ)\Theta(zt^3Q^{m-1})$,
with $b_{-1}=0$. On the right the coefficient of $YG_m$ is $b_m$,
and that of $G_{m+2}$ is
\[
 b_{m+2}b_1
 \frac{Q\Theta(s)\Theta(Q^{m+1})}
      {\Theta(sQ)\Theta(sQ^{m+2})}.
\]
These two monomials determine $M_m$. Finally the limit of $L/K_2$ at
$u=Q^2/s$, $v=sQ^{m+1}$ is
\[
 \frac{\Theta(s^2Q^{m+1})\Theta(s^2Q^m)}
      {\Theta(sQ^{m+1})\Theta(sQ^m)}
 \Theta(zt^2)\Theta(ztQ^m).
\]
This gives the stated last coefficient.
\end{proof}

%% file: sections/dual-four-tail-two-box.tex
\subsubsection{The two-box identity on a four-particle tail}
\label{sec:dual-four-tail-two-box}
\begin{corollary}\label{prop:dual-four-tail-two-box}
The four-particle minor with powers $(4,3,1,0)$ satisfies the two-box
identity for every partition $\mu$ at generic $Q,t$, identically in
$\omega$. It is determined by its values at the four spectral zeros.
\end{corollary}
\begin{proof}
Take $n=4$, $j=2$ in \eqref{eq:dual-ers-omitted-pieri}.
The minor on the left has column powers $(4,3,1,0)$. Its ordinary
counterpart has powers $\delta=(3,2,1,0)$. We use the monic waves of
Theorem~\ref{thm:dual-all-rank-pieri} and put
$u_i=t^{4-i}Q^{\mu_i}$. At $z=u_i^{-1}$ only pairs containing $i$
contribute. Write $W_I(u)$ for the strip weight in
\eqref{eq:dual-ers-omitted-pieri}. Substituting the ordinary alternant
for each $G_{\mu+e_I}$ gives the four equations
\begin{equation}\label{eq:dual-four-tail-eval}
 A_{4310}(u_i^{-1})P_\mu
 =
 \sum_{\substack{|I|=2,\ i\in I\\ \mu+e_I\text{ a partition}}}
 W_I(u)
 \prod_{b\in I}\frac{\Theta(tu_b/u_i)}{\Theta(Qu_b/u_i)}
 A_{3210}(u_i^{-1})P_{\mu+e_I}.
\end{equation}
Each monomial coefficient of the original difference is a section
of degree four in $z$ with Abel product $(t^2\prod_i u_i)^{-1}$.
The product of the four evaluation points is $(\prod_i u_i)^{-1}$.
Thus these evaluations suffice at generic parameters, including when
some parts of $\mu$ agree. At an interior partition up to three pairs
can contribute to a single evaluation.
\end{proof}

\paragraph{A cut after row $k$.}
Let $\lambda=\mu+(1,1,0,0)$. For a partition $\nu\leq\lambda$ in
dominance order put
\[
 d_k=\sum_{i=1}^k(\lambda_i-\nu_i),\qquad 1\leq k\leq3.
\]
A cut $d_k=0$ factors the calculation at $x^{\delta+\nu}$ into
two smaller alternants.
Put $l=4-k$. Only the component of maximal degree
in $x_1,\ldots,x_k$ can contribute. In $P_\mu$ this component is
$P_{(\mu_1,\ldots,\mu_k)}P_{(\mu_{k+1},\ldots,\mu_4)}$ in the
two sets of variables. Indeed, after $k$ branchings the remaining
partition must be the smallest allowed tail $(\mu_{k+1},\ldots,\mu_4)$.
Interlacing forces this same suffix at every preceding level. In the
branching product of Proposition~\ref{prop:dual-ers-conditional-branch},
each frozen index $j$ satisfies $U_j=V_{j+1}$, and its four-factor
ratios cancel. The unrestricted part of the product is exactly the
smaller branching coefficient.

The largest $k$ column powers must likewise be assigned to the first
$k$ variables. Put $r=\min(k,2)$. Removing the common power $l$ from
these columns contributes $(x_1\cdots x_k)^l$ and changes their
spectral argument to $zt^l$. The two blocks have respective strip
sizes $r$ and $2-r$. Applying the same argument to the ordinary
alternant gives the corresponding factorization of $G$ since its
scalar section factors with the same shift. On the right only strips
with $|I\cap\{1,\ldots,k\}|=r$ survive. Hence no factor
$\psi(u_a/u_b)$ crosses the cut. At $k=1$ the second block uses the
three-particle one-box identity. At $k=2$ both blocks use outside
columns. At $k=3$ the first block uses the three-particle two-box
identity. This proves the assertion for every cut, also at ties.

\paragraph{The Schur specialization.}
At $t=Q$ the identity simplifies for every partition. In a monomial term whose input exponents are
$a_i$ and whose assigned columns are $h_i$, the $i$th spectral
factor is $\Theta(zQ^{a_i+h_i})$. It depends only on the output
exponent and can be removed from each coefficient on both sides.
Here $P_\mu=s_\mu$, $G_\mu=\Delta s_\mu$, and the admissible
Pieri weights are one. The remaining identity is the ordinary
Schur Pieri rule for $e_2s_\mu$, multiplied by $\Delta$.

The ancillary files retain the independent interpolation calculations
for the three-particle minors and the coefficient checks for
\eqref{eq:dual-four-tail-eval}. The proof of
Theorem~\ref{thm:dual-all-rank-pieri} uses only the one-particle
base case and the induction above.

%% file: sections/quantum-dual-period.tex
\paragraph{Translation of the coupling by a momentum period.}
Fix $0<|\omega|<1$, put $Q=q_{\rm s}\ne0$, and write
$M=\binom N2$. On symmetric homogeneous polynomials of degree $d$ let
$A(z;t)=\Delta D(z;t)$, with $D(z;t)$ given by
\eqref{eq:qup-alternant}. The map $A(z;t)$ takes values in alternating
polynomials of degree $d+M$. Multiplication by $\Delta$ identifies
these two spaces. For $m\in\mathbb Z$ let $\Gamma_m$ act on monomials by
\[
 \Gamma_m x^\alpha=Q^{-m\sum_i\binom{\alpha_i}{2}}x^\alpha .
\]
It is invertible and preserves both symmetry types.

\begin{proposition}\label{prop:dual-rs-coupling-period}
Replacing $t$ by $\omega^m t$ preserves commutativity of the
left-normalized pencil on each homogeneous block, wherever the
reference operators used for normalization are invertible.
In particular, for $t=\omega^m$ and $t=Q\omega^m$ all the
Hamiltonians $D_0^{-1}D_r$ commute on every such block.
\end{proposition}
\begin{proof}
Use the column powers $j=N-1,\ldots,0$ in \eqref{eq:qup-alternant}.
The identities
\[
 \Theta_\omega(\omega^{mj}v)
 =(-v)^{-mj}\omega^{-\binom{mj}{2}}\Theta_\omega(v),
 \qquad
 \Gamma_m x_i^j\Gamma_m^{-1}
 =Q^{-m\binom j2}x_i^jT_i^{-mj}
\]
hold for all the indicated integers. The first applies to
$v=zt^j T_i$ since each $T_i$ is diagonal on monomials.
The second follows by acting on $x^\alpha$. Thus, with a nonzero
scalar $C$ independent of $z$ and $d$, the determinant gives
\[
 A(z;\omega^m t)
 = C z^{-mM}\,\Gamma_m A(z;t)\Gamma_m^{-1},
 \qquad
 C=\prod_{j=0}^{N-1}(-1)^{mj}
 \omega^{-\binom{mj}{2}}t^{-mj^2}Q^{m\binom j2}.
\]
The left $\Gamma_m$ acts on the alternating target and the right
one on the symmetric source. For an invertible reference $A(u;t)$
the ratio $A(u;t)^{-1}A(z;t)$ on the source equals
$D(u;t)^{-1}D(z;t)$. At the translated coupling the corresponding
ratio is $(z/u)^{-mM}$ times its conjugate by $\Gamma_m$.
If one reference produces commuting coefficients, so does every
invertible reference coefficient. Indeed, writing the reference
ratio as $J(z)$, normalization by its zero coefficient gives
$([z^0]J(z))^{-1}J(z)$, whose coefficients still commute.
The converse uses the translation by $-m$.

At $t=1$ the current is $\prod_i\Theta_\omega(zT_i)$.
At $t=Q$ it is the conjugate of that product by multiplication by
$\Delta$, as in Theorem~\ref{thm:dell-quantum-equal-shift}. These formulas give
commutativity before translating the coupling. All statements on a
homogeneous block are meromorphic in the parameters. No invertibility
at an exceptional zero of the chosen denominator is required.
\end{proof}
All translates of a given $t$ represent the same point of the
momentum elliptic curve. This translation identity alone therefore
does not give commutativity at a general point of that curve.

%% file: sections/rep-daha-2.tex
\subsection{The ordered DAHA module at the position degeneration}
\label{sec:daha-dual-ers}
At $p=0$ only the empty partition contributes to the ordered minors
in Theorem~\ref{thm:dell-hall-current}. The normalized theta product
retains the momentum parameter $\omega$. To realize it on the dual
elliptic waves we transport both the position and the spectral
operators of the ordinary Laurent polynomial representation.

Use $\mathcal P=\mathbb C(Q,t)[x_1^{\pm1},\ldots,x_N^{\pm1}]$ with independent
generic $Q,t$. Let $\mathsf T_i,\Omega,Y_i,e_t$ be the finite Hecke
operators, rotation, commuting Cherednik operators and symmetrizer
of Section~\ref{low:5}, with $X_i=x_i$ in~\eqref{low:hecke}.
For a dominant integral signature $\mu$ put $V_i=t^{N-i}Q^{\mu_i}$.
Write $P_\mu^0$ for the monic Macdonald polynomial and $P_\mu^\omega$
for the monic wave of Theorem~\ref{thm:dual-all-rank-pieri}. Both
families extend to integral signatures by multiplying by powers of
$x_1\cdots x_N$. Define
\begin{align}
 R_\omega(v)&=\frac{\Theta_\omega(tv)\Theta_\omega(Qv/t)}
                    {\Theta_\omega(v)\Theta_\omega(Qv)},&
 S_\omega(v)&=\left(\frac{R_\omega(v)}{R_0(v)}\right)^{1/2},
 \label{eq:daha-dual-ratio}\\
 J P_\mu^0&=J_\mu P_\mu^\omega,&
 J_\mu&=\prod_{i<j}\prod_{d=1}^{\mu_i-\mu_j}
            S_\omega(t^{i-j}Q^{-d})^{-1} .\label{eq:daha-dual-gauge}
\end{align}
Cancel the rational factors before evaluating the ratio and use
the square root with constant term one. This is the normalization
in~\eqref{rp:miki:J}. On the full module $\mathcal P[[\omega]]$ put
\begin{equation}\label{eq:daha-dual-lift}
 \widehat J=1-e_t+Je_t,\qquad
 \mathsf X_i=\widehat J x_i\widehat J^{-1},\qquad
 \mathsf Y_i=\widehat J Y_i\widehat J^{-1},\qquad
 \widehat\Omega=\widehat J\Omega\widehat J^{-1}.
\end{equation}

\subsubsection{Two particles}
Here $Y_1=\mathsf T_1\Omega$ and $Y_2=t\Omega\mathsf T_1^{-1}$.
The product $\mathsf Y_1\mathsf Y_2=t T_1T_2$ is unchanged since
$\widehat J$ preserves total degree. On the symmetric line labeled by
$\mu=(a,b)$, put $v=V_2/V_1=t^{-1}Q^{b-a}$. The Macdonald Pieri
rule and~\eqref{eq:daha-dual-gauge} give
\begin{equation}\label{eq:daha-dual-two}
 (\mathsf X_1+\mathsf X_2)P_{(a,b)}^\omega
 =S_\omega(v/Q)^{-1}P_{(a+1,b)}^\omega
   +R_0(v)S_\omega(v)P_{(a,b+1)}^\omega .
\end{equation}
The last term is omitted at $a=b$. Indeed the two ratios of the
new to the old $J_\mu$ are $S_\omega(v/Q)^{-1}$ and $S_\omega(v)$.
Thus even the raising of one box distinguishes the conjugated
coordinates from the root current in~\eqref{rp:edim:eq:ket}, whose
two coefficients after scalar normalization are $1$ and $R_\omega(v)$.
Indeed the linear term in~\eqref{eq:daha-dual-ratio} gives
\[
 [\omega]S_\omega(u)=
 \frac12(1-t)(1-Q/t)\left(u+\frac1{Qu}\right).
\]
This follows by removing the constant factor from each theta
function before expanding. At $u=v/Q$ the expression is generically
nonzero, even for $a=b$ where only the first term of
\eqref{eq:daha-dual-two} survives.
The determinant $\mathsf X_1\mathsf X_2=x_1x_2$ is unchanged since
$J_\mu$ depends only on $a-b$.

\subsubsection{The ordered action and its spherical restriction}
\begin{theorem}\label{thm:daha-dual-ers}
For every $N$ the operators~\eqref{eq:daha-dual-lift} and $\mathsf T_i$
give a faithful representation of the type-$A$ double affine Hecke
algebra completed in $\omega$. Both Bernstein relations hold, and the
rotation on the position variables is
\begin{align*}
 \mathsf T_i\mathsf X_i\mathsf T_i&=t\mathsf X_{i+1},&
 \mathsf T_i\mathsf Y_{i+1}\mathsf T_i&=t\mathsf Y_i,\\
 \widehat\Omega\mathsf X_1\widehat\Omega^{-1}&=Q\mathsf X_N,&
 \widehat\Omega\mathsf X_j\widehat\Omega^{-1}&=\mathsf X_{j-1}
 \qquad(j>1).
\end{align*}
The spherical identity is
\begin{equation}\label{eq:daha-dual-current}
 \left.
 \left([z^0]\prod_{i=1}^N\Theta_\omega(z\mathsf Y_i)\right)^{-1}
             \prod_{i=1}^N\Theta_\omega(z\mathsf Y_i)
 \right|_{\mathcal P^{S_N}[[\omega]]}
 =D_0^{-1}\mathcal D_{0,\omega}(z).
\end{equation}
Under the identification with the toroidal module of
Section~\ref{rep:2}, $\sum_i\mathsf Y_i^m$ on this subspace equals
$\rho_2(p_m)$ for every nonzero integer $m$.
\end{theorem}
\begin{proof}
The two monic bases coincide modulo $\omega$ by the simple
Macdonald spectrum. Thus $J=1+O(\omega)$ on the invariant
subspace. Its extension fixes $\ker e_t$ pointwise and commutes
with every $\mathsf T_i$ since $\mathsf T_i e_t=e_t\mathsf T_i=t e_t$.
Conjugation of the faithful polynomial action
\cite{LowCheMac,LowCheNS,LowKir} proves the algebra assertion.
In particular $\mathsf Y_i$ is given by~\eqref{low:Y} with
$\Omega$ replaced by $\widehat\Omega$. This rotation acts on the
position variables with shift $Q$.

Each coefficient of the theta product is symmetric Laurent in
the commuting operators and its zero mode is $1+O(\omega)$.
By~\eqref{low:macrest} the unconjugated normalized product acts on
$P_\mu^0$ by $d_\mu(z)/[z^0]d_\mu(z)$. After conjugation the
same eigenvalue occurs on $P_\mu^\omega$. The factor $J_\mu$
cancels, and Theorem~\ref{thm:dual-all-rank-pieri} identifies the
result with the left-normalized pencil. On the same basis both
power sums act by $\sum_i V_i^m$, proving the last assertion.
\end{proof}

The distinction between the two actions in Figure~\ref{fig:daha-diamond}
is visible already for $N=2$ at $\omega=0$. By
\eqref{low:hecke} and~\eqref{low:Y}, for $f=X_1+X_2$,
\[
 Y_1 f=\mathsf T_1\Omega f=QtX_1+\bigl(1+Q(t-1)\bigr)X_2 .
\]
The coefficients differ by $Q-1$. Thus an individual $Y_i$ need
not preserve the symmetric summand. The normalized theta product
does preserve it.

\paragraph{The full spherical image.}
Write $\mathscr H$ for the ordinary DAHA of Section~\ref{low:5}.
On symmetric Laurent polynomials the closed image of the toroidal
currents is
\[
 \overline{\operatorname{im}\rho_2}
   = J(e_t\mathscr H e_t)[[\omega]]J^{-1}.
\]
Indeed, Proposition~\ref{rep:spherical} identifies the closed image
at oval~3 with $(e_t\mathscr H e_t)[[\omega]]$ after renaming its
elliptic parameter. The intertwiner of Theorem~\ref{rp:miki:inter}
is $G^{-1}J^{-1}$, where $G$ and $G^{-1}$ are symmetric Laurent
multipliers coefficientwise by~\eqref{rp:miki:G}. Conjugation by
$G$ therefore preserves that image. This proves the equality and
explains why the symmetric position operators in the dual image
are $J e_r(x)J^{-1}$. Corollary~\ref{rep:wall-proper} tests exactly
which of the original $e_r(x)$ still act there by multiplication.

\paragraph{Why the normalization matters.}
The joint eigenvalues alone do not determine $J_\mu$.
Requiring the relative strip coefficient~\eqref{dbr:strip}
and $J_{\varnothing}=1$ fixes the normalization. Indeed the one-box
ratios determine the gauge on partitions from the empty partition, and determinant translation extends it to all
dominant signatures. At $\omega=0$ the gauge is the identity and
the ordered module becomes the one at oval~5.

%% file: sections/rep-cartantwo.tex
\subsection{The elliptic toroidal action on the polynomial waves}\label{rep:2}
\begingroup
\newcommand{\CT}{\operatorname{CT}}
\newcommand{\C}{\mathbb C}
\newcommand{\Z}{\mathbb Z}
\newcommand{\K}{\mathbb K}
\newcommand{\Hh}{\mathcal H}
\newcommand{\Th}{\Theta_\omega}
\newcommand{\A}[1]{A_N^{\widehat{#1}}}
The branching basis of Theorem~\ref{thm:dual-all-rank-pieri} identifies
the states of the dual particle system with dominant weights. This gives
a concrete realization of the elliptic quantum toroidal algebra of
Konno and Oshima. We determine which element acts by the normalized
current. The normalizing scalar $[z^0]d_\mu(z)$ depends on the
weight. The normalized current has constant coefficient one.
We then construct
both one-box operators from the same determinants. In these formulas
$Q$ is the particle shift, independent of the spin-chain conventions.

Use the conventions of \cite[Def.~2.3]{RepKO} at level $(0,0)$, with
$q=Q$, $\gamma^{1/2}=\psi_0^\pm=1$. Identify the surviving elliptic
parameters $p=\omega$ of the two different boundaries for this comparison.
Take $Q,t$ algebraically independent and $\K=\C(Q,t)$. All spaces are
completed in $\omega$. Write
\[
 \theta(v)=(v;\omega)_\infty(\omega/v;\omega)_\infty,\qquad
 \Th(v)=(\omega;\omega)_\infty\theta(v),\qquad
 \delta(v)=\sum_{m\in\Z}v^m .
\]
Set $T_i f(x)=f(x_1,\ldots,Qx_i,\ldots,x_N)$ and
$\Delta(x)=\prod_{i<j}(x_i-x_j)$. The input from Theorem~\ref{thm:dual-all-rank-pieri} is
\begin{align}
 D(z)&=\Delta(x)^{-1}\det_{i,j}\big[x_i^{N-j}\Th(zt^{N-j}T_i)\big],
 & D_0&=[z^0]D(z),\notag\\
 \Hh(z)P_\mu&=\frac{d_\mu(z)}{[z^0]d_\mu(z)}P_\mu,
 &\Hh(z)&=D_0^{-1}D(z),\label{rp:edim:eq:pencil}\\
 d_\mu(z)&=\prod_{i=1}^N\Th(zV_i),
 &V_i&=t^{N-i}Q^{\mu_i} .\notag
\end{align}
Here $P_\mu=P_\mu^{(Q,t,\omega)}$ is the monic branching polynomial.
Extend to all dominant integral weights by $P_{\mu+k(1,\dots,1)}
=(x_1\cdots x_N)^kP_\mu$. Indeed $D(z)(x_1\cdots x_N)^k
=(x_1\cdots x_N)^kD(Q^kz)$ and the zero coefficient is unchanged
by rescaling $z$. The monic identification follows from the simple
Macdonald spectrum modulo $\omega$. These waves form a topological basis
of the symmetric Laurent polynomials completed in $\omega$.

\paragraph{The action.}
Put $c_m=(1-t^{-m})(1-(t/Q)^m)/m$ for $m\ne0$, and set
\[
 R(v)=\frac{\theta(tv)\theta(Qv/t)}{\theta(v)\theta(Qv)},\quad
 A_i^+=\prod_{j<i}R(V_i/V_j),\quad A_i^-=\prod_{j>i}R(V_j/V_i).
\]
Transport \cite[Prop.~C.1]{RepKO} with $u=t^{N-1}$ by $|\mu\rangle\mapsto P_\mu$.
The left action $\rho_2$ is
\begin{align}
 \alpha_mP_\mu &= c_m\sum_i V_i^m P_\mu,\notag\\
 x^+(w)P_\mu&=a^+\sum_i A_i^+\delta(V_i/w)P_{\mu+e_i},\qquad
 x^-(w)P_\mu=a^-\sum_i A_i^-\delta(V_i/(Qw))P_{\mu-e_i}.\label{rp:edim:eq:ket}
\end{align}
Only dominant shifts occur, since $R(t^{-1})=0$. There is no wall
at $\mu_N=0$. With $(a,b;\omega)_\infty=(a;\omega)_\infty(b;\omega)_\infty$,
\[
 a^+=(1-t)\frac{(\omega t/Q,\omega/t;\omega)_\infty}
 {(\omega,\omega/Q;\omega)_\infty},\qquad
 a^-=(1-t^{-1})\frac{(\omega Q/t,\omega t;\omega)_\infty}
 {(\omega,\omega Q;\omega)_\infty}.
\]

\subsubsection{The normalized Cartan current}
At this level the Cartan modes commute. Write $p_m=\alpha_m/c_m$,
$m\ne0$, so that their images are power sums. Use $[z^0]$ or $\CT_z$
for the constant Laurent coefficient in $z$.

\begin{theorem}\label{rp:edim:th:cartan}
For every $N$, form the following series in the completed Cartan algebra.
\begin{equation}\label{rp:edim:eq:theta}
 \mathcal T(z)=
 \exp\!\left(-\sum_{m>0}
 \frac{z^mp_m+\omega^m z^{-m}p_{-m}}{m(1-\omega^m)}\right).
\end{equation}
Then
\[
 \rho_2\left(\frac{\mathcal T(z)}{[z^0]\mathcal T(z)}\right)
       =D_0^{-1}D(z).
\]
Writing $\Hh(z)=\sum_{r\in\Z}(-z)^r H_r$, the completed Cartan
image is freely generated, with $H_N$ inverted, by $H_1,\ldots,H_N$.
\end{theorem}

\begin{proof}
Use the iterated ring $\K[p_m:m\ne0]((z))[[\omega]]$.
At order $k$ the lowest possible power of $z$ is $-k$. Modulo
$\omega$ the exponential has constant coefficient one and no negative
powers, so its constant coefficient is an $\omega$-adic unit.
Expanding both products in $\theta$ gives
\[
 \rho_2(\mathcal T(z))P_\mu
 =\prod_i\theta(zV_i)P_\mu
 =(\omega;\omega)_\infty^{-N}d_\mu(z)P_\mu .
\]
The scalar cancels and \eqref{rp:edim:eq:pencil} proves the first claim.

Let $e_r$ denote the elementary symmetric functions of $V$. The
dominant $Q$-lattice is Zariski dense, as seen by varying the $N-1$
successive gaps and the last weight independently. Newton's identities
therefore identify the completed Cartan image with
$\K[e_1,\ldots,e_{N-1},e_N^{\pm1}][[\omega]]$.
Theta quasiperiodicity gives
\[
 H_{r+N}=\omega^r e_N H_r,\qquad H_0=1,\quad H_N=e_N .
\]
This identity is understood after allowing $\omega^{-1}$ when $r<0$.
Since $H_r=e_r+O(\omega)$ for $1\le r\le N$, substitution $e_r\mapsto H_r$
has an inverse obtained recursively in $\omega$.
\end{proof}

\paragraph{The ordinary Drinfeld currents.}
With the expansion at $w=\infty$ for $+$ and at $w=0$ for $-$,
both are the expansions of a single meromorphic expression
\begin{equation}\label{rp:edim:eq:drinfeld}
 \rho_2(\psi^\pm(w))=
 \left[
 \frac{\Hh(t^{-1}/w)\Hh(t/(Qw))}
      {\Hh(1/w)\Hh(Q^{-1}/w)}
 \right]_\pm .
\end{equation}
Indeed on a wave this ratio is $\prod_i R(w/V_i)$ by theta inversion.
Expanding the logarithm gives exactly \cite[Def.~2.3]{RepKO}.
This separates the normalized theta product from the Drinfeld current
formed from its four spectral translates. Compare the vertical
construction in \cite[\S7]{QUpMMZ}.

\paragraph{Recovering the Cartan modes.}
For $m>0$ the two coefficients of $\log \Hh(z)$ give
\[
 \rho_2(p_m)=-m(1-\omega^m)[z^m]\log\Hh(z),\qquad
 \rho_2(p_{-m})=-\frac{m(1-\omega^m)}{\omega^m}
                   [z^{-m}]\log\Hh(z).
\]
The last division is exact by \eqref{rp:edim:eq:theta}. Take the logarithm
first modulo $\omega$ in $1+z\K[e_1,\dots,e_N][[z]]$, then lift it
$\omega$-adically. Thus each Cartan mode is an explicit difference
operator, with finitely many shifts at each order in $\omega$.

\subsubsection{Both root currents from the particle determinants}

For $0\le j\le N$ let $\A j(z)$ be the alternant with columns
$x_i^\ell\Th(zt^\ell T_i)$ in decreasing order of the powers
$N,N-1,\ldots,0$, omitting $\ell=j$. Thus $\A N(z)=\Delta D(z)$.
Use the operators from the proof of Theorem~\ref{thm:dual-all-rank-pieri},
\[
 B_r(z)=\A N(z)^{-1}\A{N-r}(z),\qquad
 b(y)=\frac{\theta(ty)}{\theta(Qy)} .
\]
At $\omega=0$, the $z$-constant terms of $\A N$ and $\A0$ are
$\Delta$ and $(\prod x_i)\Delta$, respectively. Their inverses exist
in the ring of formal series in $\omega$ with coefficients Laurent in $z$
over rational difference operators, expanding first at $z=0$ modulo
$\omega$. Each fixed bidegree uses only finitely many shifts.

\begin{proposition}\label{rp:edim:prop:root}
The two root zero modes in the particle variables are
\begin{align}
 \rho_2(x^+_0)&=
 a^+\frac{\CT_z\big(\A N(z)^{-1}\A{N-1}(z)\big)}
              {\CT_y b(y)},\label{rp:edim:eq:raise}\\
 \rho_2(x^-_0)&=
 a^-\frac{\CT_z\big(\A0(z)^{-1}\A1(z)\big)}
              {\CT_y b(y)^{-1}}.\label{rp:edim:eq:lower}
\end{align}
The remaining modes, with $x^\pm(w)=\sum_m x^\pm_m w^{-m}$, are
\[
 x^+_m=\frac{[p_m,x^+_0]}{Q^m-1},\qquad
 x^-_m=\frac{[p_m,x^-_0]}{1-Q^m}\qquad (m\ne0)
\]
in this representation.
\end{proposition}
\begin{proof}
For $\psi(v)=R(v^{-1})$, the omitted-column identity gives
\begin{equation}\label{rp:edim:eq:strip}
 B_r(z)P_\mu
 =\sum_{|I|=r}
 \prod_{\substack{j<i\\j\notin I,\ i\in I}}\psi(V_j/V_i)
 \prod_{i\in I}b(zV_i)\,P_{\mu+e_I},
 \qquad e_I=\sum_{i\in I}e_i .
\end{equation}
The determinant shift extends this formula to integral weights by
$z\mapsto Q^kz$ in the alternants. For $r=1$ the first product is
$A_i^+$. For $r=N-1$ and $I^c=\{i\}$ it is $A_i^-$.
Now $B_N(z)$ raises every row with coefficient $\prod_j b(zV_j)$.
Its inverse must be evaluated at the preimage $\mu-e_i$, so
\[
 \A0(z)^{-1}\A1(z)P_\mu=B_N(z)^{-1}B_{N-1}(z)P_\mu
 =\sum_i A_i^-\, b(zV_i/Q)^{-1}P_{\mu-e_i}.
\]
A dilation preserves the constant coefficient, and both scalar denominators
in \eqref{rp:edim:eq:raise}--\eqref{rp:edim:eq:lower} are $1+O(\omega)$.
For the commutators use the change in the power sum under the corresponding
shift. It is $(Q^m-1)V_i^m$ or $(1-Q^m)(V_i/Q)^m$.
\end{proof}

\paragraph{Two particles.}
Put $v=V_2/V_1$. Then $x^+_0/a^+$ sends $P_{(a,b)}$ to
$P_{(a+1,b)}+R(v)P_{(a,b+1)}$, while $x^-_0/a^-$ gives
$R(v)P_{(a-1,b)}+P_{(a,b-1)}$. At $a=b$ the two forbidden terms
vanish. The ratios of alternants in the two formulas have the same
numerator and different left denominators.

\paragraph{The denominator already matters at $N=2$.}
For $V_1=tQ^{\mu_1}$ and $V_2=Q^{\mu_2}$ the constant coefficient
of the theta product in the series convention of oval 2 is
\[
 [z^0]d_\mu(z)=
 \sum_{n\in\Z}\omega^{n^2}(V_1/V_2)^n
 =1+\omega(V_1/V_2+V_2/V_1)+O(\omega^4).
\]
The normalized first Hamiltonian has eigenvalue
\[
 \frac{\sum_{n\in\Z}\omega^{n(n-1)}V_1^n V_2^{1-n}}
      {\sum_{n\in\Z}\omega^{n^2}(V_1/V_2)^n}.
\]
The $N$-particle identity of Theorem~\ref{rp:edim:th:cartan} retains this
weight-dependent normalization at every order.
\par\endgroup

%% file: sections/rep-strips.tex
\subsection{The finite Laumon matrix over the two parameter curves}\label{rep:strips}
\begingroup
\newcommand{\C}{\mathbb C}
\newcommand{\Z}{\mathbb Z}
\newcommand{\D}{\mathsf D}
\newcommand{\Hh}{\mathcal H}
\newcommand{\cP}{\mathcal P}
\newcommand{\cB}{\mathscr B}
\newcommand{\CC}{\mathsf C}
\newcommand{\BB}{\mathsf B}
\newcommand{\bc}{\widehat{\mathsf C}}
\newcommand{\bu}{\widehat{\mathsf U}}
\newcommand{\bb}{\widehat{\mathsf B}}
\newcommand{\uu}{\mathsf U}
\newcommand{\ord}{\mathsf E}
So far $Q$ and $t$ have been chosen on the multiplicative cover.
We now allow both to vary on the elliptic curve. A single auxiliary
coordinate records how the lines of the matrix entries change when
we change either lift. The coefficients of the branching polynomials
give the finite Laumon matrix used below. The characteristic-class
calculation in Section~\ref{rp:sheaves:integ} explains this terminology.
We first work with ordered variables and then specialize the anchors
to the dominant lattice.

\subsubsection{The first nonconstant coefficient in rank two}
Put $E=\C^\times/\omega^\Z$, $0<|\omega|<1$, and
\[
 s=t/Q,\qquad \theta(v)=(v;\omega)_\infty(\omega/v;\omega)_\infty .
\]
We work meromorphically, away from poles and resonances on each
finite set of weights. The coordinates $(Q,s)$ and $(Q,t)$ give
isomorphic parameter surfaces. Use the Poincar\'e bundle $\cP(u,v)$
on $E\times E$ with factors $v^{-1}$ and $u^{-1}$ under the two
periods \cite[eq.~(24)]{IntroAO}. Put $\cB=\cP(Q,s)$.

For $\mu=(a,b)$, $a\ge b$, write $r=a-b$. The unmodified Laumon
wave in the monic normalization of Theorems~\ref{thm:dual-all-rank-pieri} and~\ref{rp:sheaves:laumon} is
\begin{align}
 P^\omega_{a,b}(x)
 &=\sum_{j=0}^r c_{r,j}x_1^{a-j}x_2^{b+j},\notag\\
 c_{r,j}
 &=\prod_{l=0}^{j-1}
 \frac{\theta(tQ^l)\theta(Q^{r-l})}
      {\theta(Q^{l+1})\theta(tQ^{r-1-l})}.
 \label{rp:dynamical:twowave}
\end{align}
The coefficient belongs to $\cB^{j(j-r)}$ by theta
quasiperiodicity. In particular
\[
 P^\omega_{2,0}=x_1^2+x_2^2+c_{2,1}x_1x_2,\qquad
 c_{2,1}=\frac{\theta(t)\theta(Q^2)}{\theta(Q)\theta(tQ)}
 \ \in\ \cB^{-1}.
\]
Here and below membership in a line means a meromorphic section.
The variables $x_i$ label Laurent monomials. The elliptic variables
of the ordered particle problem will be denoted by $X_i$.

\subsubsection{The dynamical shift on the double line}\label{rep:bietrans}
A section $f(\xi)$ of $\cP(\xi,s)$ satisfies
$f(\omega\xi)=s^{-1}f(\xi)$. Keep the parameter multipliers as well.
Set $Tf(\xi)=f(Q\xi)$. Rigidification of the biextension gives
\begin{equation}\label{rp:dynamical:Pshift}
 \cP(Q^j\xi,s)=\cP(\xi,s)\otimes\cB^j .
\end{equation}
Consequently $c_{2,1}T$ is a global operator on $\cP(\xi,s)$.
In the ordered bases $(2,0),(1,1)$ of point states and symmetric
monomials, the Laumon matrix and its inverse are
\[
 \bc=\begin{pmatrix}1&0\\ c_{2,1}T&1\end{pmatrix},
 \qquad \bc^{-1}=\begin{pmatrix}1&0\\-c_{2,1}T&1\end{pmatrix}.
\]
For example, replacing $Q$ by $\omega Q$ with $s$ fixed multiplies
$c_{2,1}$ by $s$. The translation now takes the value of the section
at $\omega Q\xi$, which cancels that factor. The other period
is equally necessary. Under $s\mapsto\omega s$ the coefficient
gets $Q$, while the translated section gets $(Q\xi)^{-1}$. The
remaining $\xi^{-1}$ is the required multiplier.

For $k(m)=\sum_i\binom{m_i}{2}$ one has
$k(a-j,b+j)-k(a,b)=j(j-r)$. Thus in \eqref{rp:dynamical:twowave} each
coefficient acts by
\[
 c_{r,j}\,T^{j(r-j)}.
\]
The shifts in a composition telescope along the sequence of weights.

\paragraph{Why the shift uses $Q$.}
The construction in Section~\ref{rep:mukai} translates $x_i$ by $s^{n_i}$
in the lines $\cP(x_i,Q^{m_i})$. The excess line is
$\cB^{m\cdot n}$, since
$k(m+n)-k(m)-k(n)=m\cdot n$. Formula \eqref{rp:dynamical:Pshift}
uses the other argument of the same biextension. One can equally
take $\cP(\xi,Q)$ and $Tf(\xi)=f(s\xi)$ in the discrete matrices.
The choice in \eqref{rp:dynamical:Pshift} extends to the continuous ordered
particle coordinates without choosing logarithms.

\paragraph{A first failure of ordinary multiplication.}
The coefficient of $P^\omega_{2,2}$ in
$(x_1+x_2)P^\omega_{3,0}$ after subtracting the two allowed strips is
\[
 2c_{3,1}-c_{4,2}-c_{2,1}(1+c_{3,1}-c_{4,1}).
\]
It cannot vanish identically. Under $s\mapsto\omega^l s$ at fixed
$Q$ the isolated term $-c_{2,1}$ carries $Q^l$ and all the other
terms carry $Q^{jl}$ with $j\ge2$. The corrected operation must
change the multiplication rule.

\subsubsection{The determinant that replaces multiplication in rank two}\label{rep:twodet}
Write $T_i f(x)=f(x_1,\ldots,Qx_i,\ldots)$ on the polynomial
variables. Let $A_{ij}(z)$ be the two-column determinant with
columns of powers $i>j$, the entry in row $a$ of column $l$
being $x_a^l\theta(zt^l T_a)$. Define
\[
 R(u)=\frac{\theta(tu)\theta(Qu/t)}{\theta(u)\theta(Qu)},\quad
 b(y)=\frac{\theta(ty)}{\theta(Qy)},\quad
 \ell=\frac{\theta(t)\theta(Q/t)}{\theta(Q)} .
\]
We will use two ratios with the inverse on the left,
\[
 \BB_1(z)=\frac{A_{10}(z)^{-1}A_{20}(z)}{\ell b(z)},\qquad
 \BB_2(z)=\frac{A_{10}(z)^{-1}A_{21}(z)}{\ell b(z)^2}.
\]
The inverses are between the corresponding symmetric and alternating
spaces. Work first in each homogeneous polynomial degree.

Set $V_1=tQ^a$, $V_2=Q^b$, $v=V_2/V_1$. On the point basis let
\begin{align*}
 \bu_1(z)|a,b\rangle
 &= \frac{b(zV_1)}{\ell b(z)}\,T^{-a}|a+1,b\rangle
 + \frac{R(v)b(zV_2)}{\ell b(z)}\,T^{-b}|a,b+1\rangle,\\
 \bu_2(z)|a,b\rangle
 &=\frac{b(zV_1)b(zV_2)}{\ell b(z)^2}\,
 T^{-a-b}|a+1,b+1\rangle .
\end{align*}
The translations act on the coefficient of the incoming state.
The forbidden second edge vanishes at $a=b$. Put a hat on a
matrix by replacing its entry $M_{n m}$ by
$M_{n m}T^{k(m)-k(n)}$. We obtain
\[
 \bb_j(z)\bc=\bc\bu_j(z),\qquad j=1,2.
\]
For example, on the input $(1,0)$ put
$u=b(ztQ)/(\ell b(z))$ and $v'=R(1/(tQ))/\ell$. The two entries
of the output of $\bb_1$ in degree two are
\[
 uT^{-1},\qquad u c_{2,1}+v'.
\]
To see this directly, the first coefficient of $A_{20}$ is
$\theta(zt^2Q)\theta(z)$ and its second is
$\theta(zt^2)\theta(zQ)$. The diagonal of $A_{10}$ is
$\theta(ztQ^2)\theta(z),\theta(ztQ)\theta(zQ)$ and the lower
entry is $-\theta(zt)\theta(zQ^2)$. Back substitution gives the
two formulas by the three-term theta identity. The proof for all
$(a,b)$ follows in Section~\ref{rp:dynamical:strips}.

\subsubsection{The global ordered eRS operator in arbitrary rank}\label{rp:dynamical:ordsec}
Put $\rho_i=N-i$, $X=(X_1,\ldots,X_N)\in E^N$, and let $Q_I$
multiply the coordinates in $I$ by $Q$. For $r=|I|$ define
\begin{align}
 R_I(X)&=\prod_{\substack{j<i\\j\notin I,\ i\in I}}R(X_i/X_j),
 & u_I(X)&=\prod_{i\in I}\frac{X_i}{t^{\rho_i}},\notag\\
 \delta_r&=r(N-1)-\tbinom r2,
 & Z_r(z)&=b(z)^r\ell^{\delta_r},\notag\\
 a_I(X;z)&=Z_r(z)^{-1} R_I(X)\prod_{i\in I}b(zX_i).
 \label{rp:dynamical:coeff}
\end{align}
Here $e_I$ denotes the indicator vector of the subset $I$.
All sections are meromorphic. In particular, a division by $Z_r$
is understood on its invertibility locus and then by continuation.

\begin{theorem}\label{rp:dynamical:continuous}
The operators on the pullback of $\cP(\xi,s)$ to the ordered
particle torus defined by
\[
 (\ord_r(z)f)(X,\xi)=
 \sum_{|I|=r}a_I(X;z)
 f\bigl(Q_I X,\xi/u_I(X)\bigr)
\]
descend in $X,\xi,z,Q,t$. For fixed generic $z$ the $N$ operators
commute.
\end{theorem}
\begin{proof}
The theta law $\theta(\omega y)=-y^{-1}\theta(y)$ shows that
$R(u)$ is elliptic in $u$ and has the same parameter multipliers
as $\ell$. In the variables $(Q,s)$ these are
$s^{-1},(\omega Qs^2)^{-1}$, those of $\cP(t,s)$.
Also $b(zX_i)/b(z)$ has precisely the factors of $\cP(X_i,s)$.
The number of factors of $R$ is
$\sum_{i\in I}(i-1)-\binom r2=\delta_r-\sum_{i\in I}\rho_i$.
The Poincar\'e law now gives
\begin{equation}\label{rp:dynamical:aLine}
 a_I\ \in\
 \bigotimes_{i\in I}
 \bigl(\cP(X_i,s)\otimes\cP(t,s)^{-\rho_i}\bigr)
 =\cP(u_I(X),s).
\end{equation}
This cancels the factor $\cP(u_I^{-1},s)$ of the shifted input.
In particular there is no choice of a lift of $X$ in the translation
of $\xi$. The cancellation also holds when two or more variables
are shifted, by rigidification of the biextension.

For the commutator, a pair of subsets $I,J$ sends $\xi$ to
\[
 \frac{\xi}{u_I(X)u_J(Q_I X)}
 =\frac{\xi}{u_I(X)u_J(X)Q^{|I\cap J|}} .
\]
It depends only on the total shift $e_I+e_J$. The $b$ factors
are likewise a product of $b(zQ^h X_i)$, with
$0\le h<(e_I+e_J)_i$. Thus at each total shift the remaining
identity is the commutation of the ordered operators
$\sum_{|I|=r} R_I(X)T_I$. These are the ordinary elliptic
Ruijsenaars operators in the ordered gauge of Section~\ref{rp:sheaves:global}.
For clarity, on logarithmic lifts take
\[
 H(X)=\prod_i X_i^{(i-1)\log t/\log Q}
 \prod_{i<j}\frac{\Gamma(tX_i/X_j;\omega,Q)}
                  {\Gamma(X_i/X_j;\omega,Q)} .
\]
Using $\Gamma(Qu)=\theta(u)\Gamma(u)$, conjugation by $H$ takes
$t^{\binom r2}\sum_{|I|=r}\prod_{i\in I,j\notin I}
\theta(tX_i/X_j)/\theta(X_i/X_j)\,T_I$
to the ordered operators. Apply the eRS commutation theorem
\cite{QEllRuij} first for $|Q|<1$ and continue each finite coefficient.
\end{proof}

\paragraph{Relation to the ordinary Hamiltonians.}
The additional factor $\prod_{i\in I}b(zX_i)$ is itself the shift
ratio of
\[
 F_z(X)=\prod_i
 \frac{\Gamma(ztX_i;\omega,Q)}{\Gamma(zQX_i;\omega,Q)}.
\]
In a lifted formula before imposing the $\xi$ multipliers, suppressing
the auxiliary translation gives $Z_r^{-1}F_z^{-1}H\D_r(\omega)
H^{-1}F_z$. A constant function of $\xi$ in that frame need not
be a global section. Neither gamma gauge is needed to define the
global operators. Different $z$ give different gauges, and this
argument makes no assertion of pairwise commutation for distinct $z$.

\paragraph{The two-particle shifts.}
For $N=2$ the terms in $\ord_1$ evaluate the input at
\[
 (QX_1,X_2,t\xi/X_1),\qquad (X_1,QX_2,\xi/X_2).
\]
In $\ord_2$ the evaluation is at $(QX_1,QX_2,t\xi/(X_1X_2))$.
At $(X_1,X_2)=(tQ^a,Q^b)$ these are exactly the translations of
Section~\ref{rep:twodet}. This computation fixes the inverse in $\xi/u_I$.

\subsubsection{The finite Laumon transform and all the strips}\label{rp:dynamical:strips}
For dominant integral signatures $\mu$ put
$V_i=t^{\rho_i}Q^{\mu_i}$. Let $m_\lambda(x)$ be the sum of
distinct Laurent monomials of exponent a permutation of $\lambda$.
The unmodified finite Laumon matrix $\CC$ has columns
\[
 P_\mu^\omega(x)=\sum_\lambda c_{\lambda\mu}m_\lambda(x).
\]
Use finite polynomial degree blocks first. For integral signatures
translate by a common determinant and pass to the union. Every
dominance interval below a fixed signature at the same degree is
finite.

\begin{lemma}\label{rp:dynamical:lift}
The coefficient $c_{\lambda\mu}$ belongs to
$\cB^{k(\lambda)-k(\mu)}$. For any matrix with this transformation
law, the entries
\[
 \widehat M_{\lambda\mu}
   =M_{\lambda\mu}\,T^{k(\mu)-k(\lambda)}
\]
give global operators on copies of $\cP(\xi,s)$. This rule
preserves products and inverses whenever defined. In particular
$\bc$ is invertible.
\end{lemma}
\begin{proof}
The following computation also enters Proposition~\ref{rp:mukai:line}.
Write $d_i=-\deg E_i$ for the degrees of the flag, $d_0=d_N=0$,
$D=\sum_i d_i$ and $A_i=t^{i-1}Q^{\mu_{N+1-i}}$.
The unsorted exponent is $m_i=\mu_{N+1-i}+d_i-d_{i-1}$.
Multiplying the $2D$ cotangent weights of a fixed flag gives
\[
 Q^{D+\sum_{i<N}(d_i^2-d_i d_{i+1})}
 \prod_{i<N}(A_i/A_{i+1})^{d_i}
 =s^{-D}Q^{k(m)-k(\mu)} .
\]
For $w=s^\alpha Q^\beta$ the sums of $\alpha,\beta$ over these
weights are therefore $-D,k(m)-k(\mu)$. The contribution
$s^{-D}\prod_w\theta(sw)/\theta(w)$ has multipliers
$s^{k(\mu)-k(m)}$ and $Q^{k(\mu)-k(m)}$ under the $Q,s$ periods.
Sorting preserves $k$. Equation~\eqref{rp:dynamical:Pshift} proves descent.
Since the coefficients are independent of $\xi$, intermediate
translations cancel under matrix multiplication. Monicity and
triangularity of the branching expansion give an inverse by a finite
triangular calculation on each block.
\end{proof}

Let $A^{\widehat j}(z)$ be the $N$-row alternant with columns
$x_i^l\theta(zt^l T_i)$ in decreasing order $N,\ldots,0$,
omitting $j$. Write $A=A^{\widehat N}$ and
\begin{equation}\label{rp:dynamical:Bop}
 \BB_r(z)=Z_r(z)^{-1} A(z)^{-1}A^{\widehat{N-r}}(z),\qquad
 \uu_r(z)|\mu\rangle=\sum_{|I|=r}a_I(V;z)|\mu+e_I\rangle .
\end{equation}
Only dominant shifts are included. The inverse of $A$ acts in
the output degree after the strip is added. The diagonal in the
alternating basis of exponents $\lambda+\rho$ is
$d_\lambda(z)=\prod_i\theta(zV_i(\lambda))$, generically nonzero.
The triangularity follows by sorting $m+\sigma\rho$ for
permutations $\sigma$ and comparing partial sums.

\begin{theorem}\label{rp:dynamical:global}
For every $N$ the formulas
\[
 \bb_r(z)\bc=\bc\bu_r(z),\qquad
 \bu_r(z)|\mu\rangle=\sum_{|I|=r}
 a_I(V;z)T^{-\sum_{i\in I}\mu_i}|\mu+e_I\rangle
\]
are global meromorphic identities over $E_Q\times E_t$.
The two families commute within each family at fixed $z$.
The reverse strips are obtained by $\bb_N^{-1}\bb_{N-r}$
and $\bu_N^{-1}\bu_{N-r}$ on integral signatures.
\end{theorem}
\begin{proof}
Equation~\eqref{rp:dynamical:aLine} at the lattice point gives
\[
 u_I(V)=Q^{\sum_{i\in I}\mu_i},\qquad
 a_I(V;z)\in\cB^{\sum_{i\in I}\mu_i}
 =\cB^{k(\mu+e_I)-k(\mu)} .
\]
Thus $\bu_r$ is the transpose in the discrete labels of the
restriction of $\ord_r$ to the lattice. This operation keeps
the auxiliary translations. It is not a formal adjoint in $\xi$.
The matrix entries are commuting translations times scalars on
the cover. An inadmissible edge encounters $R(1/t)=0$.
Theorem~\ref{rp:dynamical:continuous} gives commutation.
The omitted-column Pieri rule of Theorem~\ref{thm:dual-all-rank-pieri} gives the
independent determinant identity
\[
 A^{\widehat{N-r}}(z)\,P_\mu^\omega
 = A(z)\sum_{|I|=r}R_I(V)\prod_{i\in I}b(zV_i)\,
 P_{\mu+e_I}^\omega .
\]
Hence $\BB_r\CC=\CC\uu_r$. Lemma~\ref{rp:dynamical:lift} proves the assertion.
The full strip shifts every part by one with a nonzero meromorphic
coefficient. Its inverse gives the lower formulas.
\end{proof}

\subsubsection{Direct determinant descent and the KS current}\label{rp:dynamical:pencil}
There is a check of descent independent of the eigenbasis. A term
of an alternant from exponent $m$ to exponent $n=m+l$ is, up to sign,
\[
 \prod_i\theta(zs^{l_i}Q^{n_i}).
\]
Here $l$ permutes the column powers. Put $L=\sum l_i$ and
$|n|=\sum n_i$. Holding the other coordinate fixed, we obtain the multipliers
by theta quasiperiodicity,
\begin{align*}
 s\mapsto\omega s:\quad&
 (-zt)^{-L}\left(\frac{Q}{\omega t^2}\right)^{k(l)}
 Q^{k(m)-k(n)},\\
 Q\mapsto\omega Q:\quad&
 (-z)^{-|n|}\omega^{-k(n)}Q^{-2k(n)-|n|}
 s^{k(m)-k(n)-k(l)-L}.
\end{align*}
Indeed $l\cdot n=k(n)-k(m)+k(l)+L$. In the omitted column
$N-r$ one has $L-|\rho|=r$ and
$k(l)-k(\rho)=\binom N2-\binom{N-r}2=\delta_r$.
The excess factors relative to the ordinary alternant in the same
output space are precisely the multipliers of $Z_r(z)$.
The factors depending on the alternating output cancel in the
left quotient. What remains is the line
$\cB^{k(\lambda)-k(m)}$ in entry $(\lambda,m)$ of $\BB_r$.
The $z$ multiplier also cancels. This proves the claimed
transformation law without using Pieri branching.

\paragraph{A global spectral normalization.}
At total degree $d$ fix the balanced signature $\mu_*$ of that
degree, whose parts differ by at most one. For generic $z,w$ take
\begin{equation}\label{rp:dynamical:spectral}
 \Hh_d(z,w)=\frac{d_{\mu_*}(w)}{d_{\mu_*}(z)}A(w)^{-1}A(z),
 \qquad
 h_\mu(z,w)=\frac{d_\mu(z)d_{\mu_*}(w)}
                   {d_\mu(w)d_{\mu_*}(z)} .
\end{equation}
Then
\[
 \widehat{\Hh}_d(z,w)\bc
       =\bc\,\operatorname{diag}_{|\mu|=d}h_\mu(z,w).
\]
By Theorem~\ref{thm:dual-all-rank-pieri} the alternating output of
$P_\mu^\omega$ is $d_\mu(z)G_\mu$, where $G_\mu$ is independent of $z$.
The ratio in \eqref{rp:dynamical:spectral} is elliptic in
both parameters and both spectral arguments. Under the parameter
periods the degrees of the powers of $z$ are fixed by $|\rho|$
and $d$. The balanced reference removes them. Apply
Lemma~\ref{rp:dynamical:lift} to the resulting diagonalization.

\paragraph{What the normalization retains.}
The family in \eqref{rp:dynamical:spectral} determines the spectral divisor
$\{[V_i^{-1}]\}$ by restoring the reference divisor. At generic
parameters these divisors distinguish signatures. On a marked lift
one recovers the left-normalized current by setting
\[
 F(z,w)=\frac{d_{\mu_*}(z)}{d_{\mu_*}(w)}\Hh_d(z,w),\qquad
 \big([z^0]F(z,w)\big)^{-1}F(z,w)=D_0^{-1}D(z).
\]
Here $[z^0]$ denotes the constant Laurent coefficient and
$D(z)=\Delta(x)^{-1}A(z)$, $D_0=[z^0]D(z)$. The equality follows by
canceling $A(w)^{-1}$ on the left. Use the unhatted matrices for this
recovery. The constant-term normalization itself depends on the lifts.
\par\endgroup

%% file: sections/rep-reversal.tex
\subsection{Reversal of strips and the mixed Cartan relation}\label{rep:reversal}
\begingroup
\newcommand{\cP}{\mathcal P}
\newcommand{\cB}{\mathscr B}
\newcommand{\VV}{\mathcal V}
\newcommand{\rot}{\mathfrak F}
\newcommand{\bc}{\widehat{\mathsf C}}
\newcommand{\bu}{\widehat{\mathsf U}}
\newcommand{\bb}{\widehat{\mathsf B}}
\newcommand{\uu}{\mathsf U}
\newcommand{\jj}{\mathfrak j}
Keep the parameter lines and determinant translates of
Section~\ref{rep:strips}. The opposite strips determine the reverse
action and hence the commutator of the two one-box moves. This
calculation also gives an exchange on a pair of modules. The question
of lifting it to the algebra is taken up in
Sections~\ref{rep:rigidity} and~\ref{rep:framing}.

\subsubsection{Reversing the strips}\label{rp:dynamical:reverse}
For the rest of the construction keep integral signatures and use
\[
 \bar\mu=(-\mu_N,\ldots,-\mu_1),\qquad z'=(zt^N)^{-1},\qquad
 H_z=\frac{s\,T}{b(z)b(z')\ell^{N-1}}.
\]
This $H_z$ acts on $\xi$, independently of the signature.
It is a global invertible meromorphic operator. In fact,
putting $h_z=H_z/T$, the theta laws give
\[
 h_z(\omega Q,s)=s\,h_z(Q,s),\qquad
 h_z(Q,\omega s)=Q\,h_z(Q,s)
\]
in $(Q,s)$ coordinates. In these identities $z'$ changes with $t$.
Also $h_z$ is elliptic in $z$ and $H_{z'}=H_z$.
Thus $h_z$ is in $\cB^{-1}$ and \eqref{rp:dynamical:Pshift} applies.

Let $J$ permute labels by $\mu\mapsto\bar\mu$ in the point and
symmetric monomial bases. Define the normalized reflection by
\begin{equation}\label{rp:dynamical:Jop}
 \jj_z|\mu\rangle=H_z^{-|\mu|}|\bar\mu\rangle .
\end{equation}
Write the same formula on monomials. It is an involution because
the total degree changes sign.

\begin{proposition}\label{rp:dynamical:reflection}
The two reflections satisfy $\jj_z\bc=\bc\jj_z$. For $0\le r\le N$
and $\bu_0=1$ one has
\[
 \jj_z\bu_r(z)\jj_z=
 \bu_N(z')^{-1}\bu_{N-r}(z').
\]
The same equation holds for $\bb_r$. On the diagonal family of
\eqref{rp:dynamical:spectral}, reflection changes $d$ to $-d$ and the arguments to
$(1/(zt^{N-1}),1/(wt^{N-1}))$.
\end{proposition}

\begin{proof}
First, $P^\omega_{\bar\mu}(x)=P^\omega_\mu(x^{-1})$.
For an interlacing pair $\lambda,\nu$ of lengths $n,n-1$, reverse
and negate both rows. In the branching product the index
$i\le j<n$ is replaced by $(n-j,n-i)$. The differences
$\nu_i-\nu_j$ and $\lambda_i-\lambda_{j+1}$ are preserved in the
numerator, while $\lambda_i-\nu_j$ and $\nu_i-\lambda_{j+1}$
exchange in the denominator. The weight monomial inverts.
This gives the assertion by induction. Since
$k(\bar\mu)=k(\mu)+|\mu|$, the simultaneous change of labels
leaves the translation in $\bc$ unchanged. This proves the first
identity including the normalization in \eqref{rp:dynamical:Jop}.

Next $V_i(\bar\mu)=t^{N-1}/V_{N+1-i}(\mu)$. Inversion of $\theta$
gives
\[
 b(zt^{N-1}/X)=s/b(z'X/Q).
\]
Reversing the rows exchanges the ordered pair factors with the ones
for the complementary strip. In the product
$\uu_N(z')^{-1}\uu_{N-r}(z')$ the full coefficient is evaluated at
the final lower weight. The remaining $b$ factors are therefore
$b(z'V_i/Q)^{-1}$ at the lowered indices. Before normalization by
$\jj_z$, the scalar and translation left over are
\[
 s^r\frac{Z_{N-r}(z')}{Z_N(z')Z_r(z)}T^r=H_z^r.
\]
The extra $r$ translations follow from
$k(\bar\mu)-k(\bar\lambda)=k(\mu)-k(\lambda)+r$
when $|\lambda|=|\mu|-r$. Thus
$J\bu_r(z)J=H_z^r\bu_N(z')^{-1}\bu_{N-r}(z')$.
The degree factor in \eqref{rp:dynamical:Jop} contributes $H_z^{-r}$.
Theorem~\ref{rp:dynamical:global} proves the formula for the determinants.
Finally invert the theta factors in $d_{\bar\mu}(z)$ and use
$\overline{\mu_*(d)}=\mu_*(-d)$ to obtain the spectral formula.
\end{proof}

For two particles this reads
\[
 \jj_z\bu_1(z)\jj_z=\bu_2(z')^{-1}\bu_1(z'),\qquad
 \jj_z\bu_2(z)\jj_z=\bu_2(z')^{-1}.
\]
It is essential to distinguish the two spectral inversions. The
strip contains $z'=(zt^N)^{-1}$ because the lowering coefficient
is evaluated one quantum shift earlier. The Cartan divisor contains
$(zt^{N-1})^{-1}$.

\subsubsection{The mixed bracket and the Cartan divisor}\label{rp:dynamical:mixed}
The forward and reverse determinants also give a meromorphic
current relation at independent spectral arguments. On the point
side put
\[
 U(z)=\bu_1(z),\qquad L(w)=\bu_N(w)^{-1}\bu_{N-1}(w),
 \quad f(v)=\frac{b(zv)b(w)}{b(wv)b(z)}.
\]
Use the global Cartan function
\begin{align*}
 \Psi_\mu(v)&=\ell^{-N}\prod_i R(v/V_i)\\
 &=\frac{d_\mu(1/(tv))\,d_\mu(t/(Qv))}
         {\ell^N d_\mu(1/v)\,d_\mu(1/(Qv))}.
\end{align*}
The second equality follows by theta inversion. The right hand
side uses the spectral divisor of \eqref{rp:dynamical:spectral}. The line
powers cancel and no Laurent coefficient is extracted.
Write $\Psi(v)$ for the corresponding diagonal operator.

\begin{proposition}\label{rp:dynamical:bracket}
At generic spectral arguments one has
\[
 [L(w),U(z)] =
 \frac{\theta(t/Q)b(w)}{b(z)b(w/(Qz))}
 \left(\Psi\bigl(1/(tw)\bigr)-\Psi\bigl(1/(Qz)\bigr)\right).
\]
The same identity holds for the corresponding determinant ratios
with the Cartan operator $\bc\Psi(v)\bc^{-1}$.
\end{proposition}
\begin{proof}
The upper and lower entries at $i$ are respectively
\begin{align*}
 &\ell^{1-N}\frac{b(zV_i)}{b(z)}
    \prod_{j<i}R(V_i/V_j)\,T^{-\mu_i},\\
 &\frac{b(w)}{b(wV_i/Q)}
    \prod_{j>i}R(V_j/V_i)\,T^{\mu_i-1}.
\end{align*}
For distinct changed rows the two paths have the same translation
and the same coefficient. In the only shared pair, raising the
later row first or lowering the earlier row first gives the same
two factors $R(v)$ and $R(Qv)$ at the original later-to-earlier
ratio. A path through a forbidden weight has zero coefficient.
For a return to the same weight the translations cancel. Use
$R(1/(Qv))=R(v)$ to write the diagonal entry as
\[
 \ell^{1-N}\sum_i\left[
 f(V_i)\prod_{j\ne i}R(V_i/V_j)
 - f(V_i/Q)\prod_{j\ne i}R(V_j/V_i)\right].
\]

This equals $\theta'(1)$ times the sum of the residues of
$f(v)\Psi_\mu(v)\,dv/v$ at $v=V_i,V_i/Q$. Indeed $R(u)\,du/u$
has residues $\ell/\theta'(1)$ and $-\ell/\theta'(1)$ at
$1,1/Q$. The two remaining poles come from $f$. At
$\alpha=1/(Qz)$ its residue with $dv/v$ is
\[
 \frac{\theta(t/Q)b(w)}{\theta'(1)b(z)b(w/(Qz))}.
\]
At $\beta=1/(tw)$ it is the negative of this expression, since
$f$ is elliptic. The residue theorem proves the formula. When a
pole from a row cancels against a zero, its residue vanishes and
the same argument applies. Conjugate by $\bc$ for the determinant
version.
\end{proof}

\paragraph{The exchange function.}
With $g(u)=R(u/Q)/R(u)$ one also has
\[
 \frac{\Psi_{\mu+e_i}(v)}{\Psi_\mu(v)}=g(v/V_i),\qquad
 g(u)=\frac{\theta(tu/Q)\theta(u/t)\theta(Qu)}
                 {\theta(u/Q)\theta(tu)\theta(Qu/t)}.
\]
For two legal upper steps on distinct rows let $U_i(z)$ be the
$i$th summand of $U(z)$. The two ordered paths satisfy
\[
 U_i(z)U_j(w)|\mu\rangle
 = g(V_i/V_j)\,U_j(w)U_i(z)|\mu\rangle .
\]
For $j<i$ the shared factor changes from $R(V_i/V_j)$ to
$R(V_i/(QV_j))$. For $i<j$ use the inversion of $R$. The remaining
factors are identical on both paths. At a wall use the cleared
identity. These are statements about the individual paths. They
do not imply an exchange law of this form for the summed currents
at arbitrary arguments.

\paragraph{Inversion.}
The same Cartan operator has the simple transformation
\[
 \Psi_{\bar\mu}(v)=\Psi_\mu\bigl(t^{N-1}/(Qv)\bigr).
\]
It follows directly from the inversion of $R$. Thus the reflection
in Section~\ref{rp:dynamical:reverse} acts on a global Cartan family as well
as on the strips. The mixed bracket and path identities are tests
of this construction beyond the commutation of the Hamiltonians.

\subsubsection{An order-four exchange on two representations}\label{rep:exchange}
Let $\VV_{\rm pt}$ and $\VV_{\rm pol}$ be the finite-support
point and Laurent monomial modules with coefficient sections of
$\cP(\xi,s)$. We keep all determinant translates. On their sum set
\begin{equation}\label{rp:dynamical:rotation}
 \rot_z(v,w)=\bigl(\jj_z\bc^{-1}w,\,\bc v\bigr).
\end{equation}
Proposition~\ref{rp:dynamical:reflection} gives
$\rot_z^2=\operatorname{diag}(\jj_z,\jj_z)$ and $\rot_z^4=1$.
In particular the conjugation cycle of the four strip operations
at a fixed $r$ is
\[
 \begin{array}{ccc}
 \bu_r(z)&\longrightarrow&\bb_r(z)\\
 \uparrow&&\downarrow\\
 \bb_N(z')^{-1}\bb_{N-r}(z')&
 \longleftarrow&\bu_N(z')^{-1}\bu_{N-r}(z').
 \end{array}
\]
Each operation in the square acts on its indicated summand and
is extended by zero on the other. The same conjugation relates the
spectral diagonal and the pencil in \eqref{rp:dynamical:spectral}. The matrix
construction of an order-four map from an intertwiner and an
involution is elementary. Its content here is the determinant
formula for the forward exchange and the independent identification
of its square with reversal of the strips.

\paragraph{The trigonometric boundary.}
On a multiplicative chart take $\omega\to0$ first, then $z\to0$.
After restoring $Z_r$ the forward coefficients on labels become
the usual Macdonald vertical-strip coefficients. The ratio of
alternants becomes multiplication by $e_r(x)$ since the numerator
is the Vandermonde with the corresponding column omitted.
The Laumon matrix becomes the monic Macdonald matrix. Similarly
$D(z)$ at $\omega=0$ is the trigonometric Macdonald generating
operator. This recovers the two forward exchanges with their
ordinary scalar normalizations.

\paragraph{Scope of the rotation.}
The two summands describe different polarizations of the spectral
calculation. In the first, the strip matrix comes from the transpose
on the ordered eRS lattice. In the second, both the spectral pencil
and the strip ratios are given by determinants. Section~\ref{rp:dynamical:ordsec}
also defines the ordered operators off that lattice. The
finite-support exchange in \eqref{rp:dynamical:rotation} does not supply a
Fourier integral on all meromorphic functions of $X$. In particular
it does not give a universal automorphism of the two-central-charge
elliptic toroidal algebra.
\par\endgroup

%% file: sections/rep-wall.tex
\subsection{Which multiplication operators survive the elliptic deformation?}
\label{rep:fixed-wall}
The determinant in Proposition~\ref{rp:edim:prop:root} replaces
multiplication by a symmetric polynomial. Is such a change necessary?
We answer this question in the two polynomial representations at
ovals~2 and~4. At $\omega=0$ these are the spherical actions of
Sections~\ref{low:5} and~\ref{low:7}. We use generic parameters and
$N\ge2$. Write $X$ for the multiplicative variables and $c$ for the
additive ones, with $T_i$ the bare $Q$-shift and $U_i$ the bare
translation by $h$. In~\eqref{low:demazure} take $w_i=c_i$, $d=h$
and coupling $g$.

\begin{proposition}\label{rep:wall}
For every operator $A$ in the respective boundary spherical image
and every $n\in\mathbb Z^N$ with $n_1>n_2$,
\begin{equation}\label{rep:wall-zero}
 [T^n]A\big|_{X_2=tX_1}=0,\qquad
 [U^n]A\big|_{c_1-c_2=-g}=0.
\end{equation}
The brackets select the indicated shift after moving coefficients
to the left and dropping final permutations on symmetric functions.
Both normalized first Hamiltonians violate this condition at order
$\omega$. In the conventions of~\eqref{eq:qup-dell-current}
and~\eqref{eq:qup-dualcm},
\begin{align}
 \left.[\omega T_1^2T_2^{-1}]\,D_0^{-1}D_1\right|_{X_2=tX_1,\,p=0}
 &=\frac{Q^2-1}{Q^2/t-1}
 \prod_{j=3}^N\frac{tQX_1-X_j}{QX_1-X_j},\label{rep:wall-mult}\\
 \left.[\omega U_1^2U_2^{-1}]\,C_0^{-1}C_1\right|_{c_1-c_2=-g}
 &=\frac{2h}{2h-g}\prod_{j=3}^N
 \left(1+\frac{g}{c_1-c_j+h}\right).\label{rep:wall-add}
\end{align}
\end{proposition}
\begin{proof}
At generic positions the finitely many shifted unordered tuples
are distinct. Interpolation by symmetric polynomials therefore
determines each coefficient uniquely. Expand each word in the
ordered generators as a sum over paths through permuted tuples.
Let $p_i$ denote the current position of the original letter $i$
and $k_i$ its accumulated shift. In~\eqref{low:hecke} start in the
usual order. The integer
\[
 k_1-k_2+\begin{cases}1,&p_1>p_2,\\0,&p_1<p_2\end{cases}
\]
starts at zero and is unchanged by $\Omega^{\pm1}$, since $\Omega$
moves the last letter to the front and increments its shift.
The first increase from zero to one requires swapping adjacent
letters $(1,2)$ at equal shifts. The coefficient of this swap is
$(tX_1-X_2)/(X_1-X_2)$, which vanishes on the indicated divisor.

In~\eqref{low:demazure} begin with the first two letters reversed,
using symmetry of the output. Interchange the two inequalities in
the displayed integer. It is invariant under the left cyclic shift.
Its first increase from zero to one requires swapping $(2,1)$ at
equal shifts. The coefficient $1-g/(c_2-c_1)$ vanishes there.
Generic parameters keep all intermediate denominators regular on
the corresponding divisor. In both cases the final integer is
positive, proving~\eqref{rep:wall-zero}.

Now take $n=2e_1-e_2$. Since $d(n)=2$, the unnormalized first mode
has no such shift at order one. In the normalized mode the only
contribution at this order is minus the shift $e_1-e_2$ of the zero
mode followed by the shift $e_1$ of the boundary Hamiltonian.
The first coefficient is $-1$ on the divisor because two entries
of the Vandermonde are exchanged. Evaluating the second coefficient
at the translated tuple gives~\eqref{rep:wall-mult}
and~\eqref{rep:wall-add}. With $p$ retained in the full current,
the multiplicative answer is
\[
 \frac{\Theta_p(Q^2)}{\Theta_p(Q^2/t)}
 \prod_{j=3}^N\frac{\Theta_p(tQX_1/X_j)}{\Theta_p(QX_1/X_j)} .
\]
\end{proof}

\begin{corollary}\label{rep:wall-reduction}
Let $P$ be the symmetric polynomial module, Laurent in the
multiplicative case. Suppose an algebra of operators on $P[[\omega]]$
over the formal scalar ring has injective reduction
$\mathscr A/\omega\mathscr A\to\operatorname{End}(P)$ with image
in the corresponding boundary spherical algebra. If it contains
the normalized first Hamiltonian, it cannot contain every unchanged
symmetric multiplication operator.
\end{corollary}
\begin{proof}
Write $M_f$ for multiplication by $f$. Assuming all these operators
belong to $\mathscr A$, use, respectively,
\[
 \delta(A)=\frac{[A,M_{\sum X_i}]}{Q-1},\qquad
 \delta(A)=\frac{[A,M_{\sum c_i^2}]}{2h}-\frac h2 A .
\]
On a shift $n$ these operations multiply its coefficient by
\[
 Y_n=\sum_i X_i\frac{Q^{n_i}-1}{Q-1},\qquad
 Y_n=\sum_i n_i c_i+\frac h2\left(\sum_i n_i^2-1\right),
\]
respectively. With $v=X$ or $v=c$ the operation
\[
 A\longmapsto\sum_{j=0}^N(-1)^j M_{e_j(v)}\,\delta^{N-j}(A)
\]
multiplies the coefficient by $\prod_i(Y_n-v_i)$. It annihilates
the shifts $e_i$ in the reduction of the first Hamiltonian. By
injectivity the resulting operator lies in $\omega\mathscr A$.
Divide by $\omega$ and reduce. At $2e_1-e_2$ we have
$Y_n=(Q+1)X_1-Q^{-1}X_2$ or $2c_1-c_2+2h$. On the corresponding
divisor it differs generically from every $v_i$, contradicting
Proposition~\ref{rep:wall}.
\end{proof}

\begin{corollary}\label{rep:wall-proper}
In the closed formal image of $\rho_2$ the elementary multipliers
$M_{e_r(X)}$ for $1\le r<N$ are all absent. The determinant and its
inverse remain multiplication operators in this image.
\end{corollary}
\begin{proof}
By Proposition~\ref{rep:spherical} and Theorem~\ref{rp:miki:inter}
the image is the conjugate of the formal extension of the boundary
spherical image by $\mathcal U_N^{-1}$. After identifying the
polynomial variables $\mathcal U_N=1+O(\omega)$, so reduction is
injective. It commutes with determinant translation of signatures
by~\eqref{rp:miki:J} and the monic determinant shift.

The image contains $[z^0]B_r(z)$. Indeed, its adjoint in
Proposition~\ref{rep:strip-pairing} is an elliptic strip shift
with the extra factors $\prod_{i\in I} b(zX_i)$. Their constant
term at each order of $\omega$ is a symmetric Laurent polynomial
in the shifted letters. The power-sum commutators in the proof
of Proposition~\ref{rep:spherical} insert each such polynomial.

In the identity $D(z)B_r(z)=\Delta^{-1}A_N^{\widehat{N-r}}(z)$, where
$D(z)=\mathcal D_{0,\omega}(z)$, the right side is the expansion of
$D(z)$ with an extra $e_r(t^nX)$ at each shift $n$, by the alternant
formula. Thus $[z^0]B_r(z)=M_{e_r(X)}+O(\omega)$. At $n=e_1-e_2$
on $X_2=tX_1$ we obtain
\[
 [\omega z^0T^n]B_r(z)
 =e_r(Q^nX)-e_r(X)
 =(Q-1)(t^{-1}-Q^{-1})X_2\,e_{r-1}(X_3,\ldots,X_N).
\]
Indeed at this order only the unit moves $e_1,-e_2$ can split $n$
between two nontrivial factors. Both possible first moves vanish
on the divisor. The direct coefficient of $D$ is $-1$ there and
$t^nX$ interchanges the two entries. If $M_{e_r(X)}$ belonged to
the image, reducing $([z^0]B_r(z)-M_{e_r(X)})/\omega$ would violate
\eqref{rep:wall-zero} for every $1\le r<N$.
\end{proof}

%% file: sections/oval-3-elliptic-rs.tex
\section[Elliptic Ruijsenaars]{Baker-Akhiezer difference opers and elliptic Ruijsenaars}
\label{sec:oval3}
Fix generic target positions and a generic value of the classical
integrals. The elliptic Ruijsenaars fiber then consists of $N!$ points. We identify
their momenta with the joint spectrum of commuting transports on
$\mathbb C[S_N]$ and construct the marked oper on the nonspecial
Abel chart. For the quantized particles we determine both the formal
joint eigenfunction and its energies. At generic shift, coupling, and
ordered spectral weights, the normalized stationary affine Laumon
series gives the wave in the homogeneous cyclic chamber, and the
normalized stationary Wilson polynomial gives all its energies,
coefficientwise in $p$ (Theorems~\ref{thm:ers-laumon-all-ranks}
and~\ref{thm:ers-wilson-all-ranks}).

\subsection{Relativistic particles and elliptic difference operators}
In 1986 Ruijsenaars and Schneider introduced relativistic many-body
systems to model soliton scattering \cite{HistRS}. Ruijsenaars then
constructed commuting quantum difference operators with elliptic
coefficients and recovered the classical integrals through their
symbols \cite{QEllRuij}. The nonrelativistic limit relates these
Hamiltonians to elliptic Calogero-Moser. A second route to the
particle equations came from Krichever and Zabrodin. They identified
elliptic pole dynamics of the non-Abelian two-dimensional Toda chain
with spin Ruijsenaars dynamics and integrated it by spectral curves
and theta functions \cite{KricheverZabrodinRS}. The spinless system
inherits the Baker-Akhiezer description used below.

At $p=0$ the particle spectral problem reduces to the Macdonald problem. Langmann, Noumi and Shiraishi
constructed convergent elliptic deformations of Macdonald eigenfunctions
in appropriate parameter domains \cite{QEllLNS}. In joint work with Bullimore and Kim, the author proposed the surface-defect partition
function as a wavefunction and tested its difference equations in
ranks two and three \cite{QEllBKK}. On the lattice side, Nijhoff, Ragnisco
and Kuznetsov related the inhomogeneous XYZ Bethe equations to a
discrete-time elliptic Ruijsenaars correspondence \cite{NRK}.
Krichever, Lipan, Wiegmann and Zabrodin obtained nested Bethe equations
from the zeros of elliptic solutions of the Hirota equation \cite{KLWZ}.
For Felder's elliptic quantum group, the algebraic Bethe ansatz gives
eigenfunctions of dynamical transfer matrices in rank two and in higher
rank \cite{FVB,HSY}. Zhang derived Baxter relations for
$\mathfrak{sl}_N$ from asymptotic representations \cite{ZhangBaxter}.

\par\smallskip\noindent\textbf{Summary of the results.}
The joint spectrum of the Felder permutation model gives the classical
elliptic Ruijsenaars momenta at fixed particle positions in arbitrary
rank. Fix a source configuration $(t,V)$ and target positions $z$.
On $\mathbb C[S_N]$, where each color occurs once, the inverse cyclic
transports of Felder's face matrix commute. Chalykh's substitution
identifies their joint eigenvalues $Y$ with solutions of
$H_k(z,Y)=H_k(t,V)$ for all $k$ \cite{HistFelder,Ch,ArchiveECM}.
For generic data the $N!$ eigenvalue tuples exhaust the classical
fiber (Section~\ref{sec:ers-spectral-coefficients}).

The eigenvalues on each joint line specify a particle matrix. On
the spectral chart of Section~\ref{sec:ba-spectral-line} its quotient
line on the common cover determines a unique nonspecial Abel divisor
of degree $N$ for general target positions. Its points are distinct
on every sheet (Section~\ref{sec:ba-regular-marking}). Ordering them
fixes the horizontal flag. Evaluating the source Baker-Akhiezer section
at those points and taking successive translates gives the oper flag
(Definition~\ref{def:oval-three-ba-oper}). The zeros of the cleared top
Wronskian recover the target positions. The proper Wronskians satisfy the
$QQ$ relations~\eqref{eq:ers-ba-qq} and give the Bethe equations at
admissible simple roots, with twists determined by the marking
(Corollary~\ref{cor:oval-three-bethe}). Constructing the permutation
eigenvectors directly from those roots remains open.

Section~\ref{sec:ers-prym} identifies the limiting DELL pencil
with the particle matrix by a diagonal change of basis. The
reduced line data give a Prym variety up to isogeny. The
$N-1$ retained points determine the spectral line after choosing
one of $N^2$ lifts on the regular chart. Its degree-$N$ Abel divisor
then supplies the Baker-Akhiezer evaluations.

For the quantized particles, Theorem~\ref{thm:ers-laumon-all-ranks}
identifies the normalized stationary affine Laumon series, with its
leading character restored, as the formal joint eigenfunction of the
elliptic Ruijsenaars Hamiltonians. This holds in every cyclic degree
of the homogeneous cyclic chamber for every $N\ge2$ and generic shift,
coupling, and ordered spectral weights. At the same framing,
Theorem~\ref{thm:ers-wilson-all-ranks} identifies all joint energies
with the coefficients of the normalized stationary full Wilson
polynomial to every order in $p$.

Setting $\omega=0$ in Theorem~\ref{thm:dell-hall-current} gives the
ordinary elliptic Ruijsenaars operators. They generate a commuting
subalgebra of the spherical DAHA completed in $p$. On the spectral
side, a choice of section stable under the finite Hecke algebra gives
an ordered factorization of their generating polynomial
(Section~\ref{sec:daha-ers}). On the Laurent position module, even
modulo $p^2$, commuting deformations of the Cherednik operators
satisfying the second Bernstein relations cannot recover both the
first Hamiltonian and the determinant
(Proposition~\ref{prop:daha-ers-vacuum}). Over the formal fraction
field, any spherical vector with the full vacuum character generates
an affine Hecke module of dimension $N!$, with one line for each
ordering of the spectral roots
(Theorem~\ref{thm:daha-vacuum-dimension}).

The evaluation pairing with the branching basis of oval~2 reverses
products. It identifies the two closed images of the level-$(0,0)$
toroidal currents as opposite algebras. At oval~3 this image is the
whole completed spherical DAHA (Theorem~\ref{rep:pairing} and
Proposition~\ref{rep:spherical}). On the localized multiplicative
cover, modifications of fractional ideals on the multiple curve
$y^N=0$ realize both modules formally in the elliptic parameter
(Theorem~\ref{rp:sheaves:modules}).

For the meromorphic currents we use ordered rows with independently
varying parameters. These representations, taken over all particle
numbers, detect every element (Theorem~\ref{rp:toroidal:main}).
At fixed $N$ the Cartan relations generate the kernel of this
ordered action (Theorem~\ref{rep:fixed-kernel}). The Cartan values
reconstruct the unordered divisor of the rows with multiplicities.
Proposition~\ref{rep:fixed-generators} gives determinant generators in
the values and jets of the current. Allowing translated diagonals
between blocks of rows gives a coassociative meromorphic coproduct
compatible with the Cartan quotient for every split of $N$
(Theorem~\ref{rep:co-main}).

\subsection{Fixed sites and the spectral cover}
\label{sec:diamond-ers}
At oval 3 the ordinary elliptic RS variables are positions
$z_i\in \mathcal{E}_\tau$ and multiplicative momenta $Y_i$. Fix the sites and
a second, auxiliary particle configuration $(t_a,V_a)$ on the same
elliptic curve. Write $\theta$ for the odd theta function and put
\[
 H_k(z,Y)=\sum_{|I|=k}\prod_{i\in I,\,j\notin I}
 \frac{\theta(z_i-z_j+\eta)}{\theta(z_i-z_j)}
 \prod_{i\in I}Y_i .
\]
The classical problem is $H_k(z,Y)=H_k(t,V)$ for every $1\le k\le N$.
Take distinct sites in each configuration, nonzero momenta, nontrivial
$B_\eta$ and nonvanishing theta ratios. For the Abel construction
we use the spectral chart of Section~\ref{sec:ba-spectral-line} and
the regular markings of Section~\ref{sec:ba-regular-marking}.
On this locus a determinant of shifted sections and a finite
spectral problem describe the same level.

\subsection{The Baker-Akhiezer difference oper}
\label{sec:ers-geometric-oper}
There are two copies of the elliptic curve in this construction. The
eigenvalue lies over the spectral parameter $u$ of the particle matrix.
The oper lives on the curve of the Baker-Akhiezer argument $x$, on
which transport uses the translation $T(x)=x-\eta$. To pass from one
to the other we evaluate a family of sections at marked spectral points
\cite{KricheverZabrodinRS,ArchiveECM}.

Let $\pi:C\to\mathcal E_\tau$ be the smooth normalized characteristic
cover of $(t,V)$, of genus $N$ on the locus under consideration, and
let $\mathcal M_0$ be its degree-$(N-1)$ spectral line with direct
image $\bigoplus_i B_{-t_i}$ and pole lattice as in
Section~\ref{sec:ba-spectral-line}. Write
$B_x=\mathcal O_{\mathcal E_\tau}([x]-[0])$ using the rigidified
Poincar\'e family. The spectral eigenvalue $\lambda$ is a meromorphic section
of $\pi^* B_\eta$, with a unique simple pole at the distinguished
point $P_+$ over $u=0$. Off the divisor $D_t=\sum_j[t_j]$,
the space of sections of $\mathcal M_0(P_+)\otimes\pi^* B_x$ is
one-dimensional. Prescribe leading coefficient one at $P_+$ and
denote the resulting section by $\psi_0(x,P)$.
Choose $N$ distinct regular points $P_a$ away from the zeros and poles of
$\lambda$, and write $u_a=\pi(P_a)$.

\begin{definition}\label{def:oval-three-ba-oper}
The marked Baker-Akhiezer Miura difference oper associated to these
data is the following $\mathrm{GL}(N)$ difference oper on the $x$-curve.
Its bundle $V_{\rm ev}=\bigoplus_{a=1}^N V^{(a)}$ has fibers
\[
 V^{(a)}_x=\left.\bigl(\mathcal M_0(P_+)\otimes\pi^*B_x\bigr)\right|_{P_a}.
\]
Each $V^{(a)}$ is flat in $x$. In its period frame the two multipliers
are $1,e^{2\pi i u_a}$. The inverse transport
$A_x:(V_{\rm ev})_{x-\eta}\to (V_{\rm ev})_x$ multiplies the
$a$th component by $\lambda(P_a)$, using
$B_{x-\eta}\otimes B_\eta\simeq B_x$. Hence its twist in the period
frames is $\operatorname{diag}(\lambda_1,\ldots,\lambda_N)$, where
$\lambda_a$ is the framed value of $\lambda(P_a)$. The ordering marks the
horizontal flag $F_{N-i}=\bigoplus_{a>i}V^{(a)}$.

Set $s(x)=(\psi_0(x,P_a))_{a=1}^N$ and $\mathcal Ds(x)=A_xs(x-\eta)$.
Require generic independence of $s,\mathcal Ds,\ldots,\mathcal D^{N-1}s$.
The oper flag $V_i$ is the saturation in $V_{\rm ev}$ of the
span of $s,\mathcal Ds,\ldots,\mathcal D^{i-1}s$ over the meromorphic functions. In particular $V_1$
extends the line of $s$ through its poles. The graded oper maps are
$\beta_i:T^*(V_i/V_{i-1})\to V_{i+1}/V_i$, induced by $A$.
\end{definition}

The identity $B_{x-\eta}\otimes B_\eta\simeq B_x$ makes each summand
map holomorphic and invertible on the $x$-curve. Its scalar depends on
the chosen spectral point. Thus each fixed ordered divisor supplies a
split twisted oper, and the twists vary as one varies the divisor on
the fixed particle level. Transport increases the index of the cyclic
span by one. Saturation extends the inclusion through the isolated
degeneracies, so that each $\beta_i$ is holomorphic everywhere and
invertible at a generic point.

Put $W_i=s\wedge\mathcal Ds\wedge\cdots
\wedge\mathcal D^{i-1}s$. This is a meromorphic section of
$\det V_i$. Each Pl\"ucker coordinate is a Wronskian of the
corresponding evaluations. For the top exterior power put
$\mathcal M=\mathcal M_0(NP_+-\sum_aP_a)$. The determinant calculation
in Lemma~\ref{lem:amsreader-ba} gives
\[
 W_N=\det_{0\le j<N,\,1\le a\le N}
 [\lambda_a^j\psi_0(x-j\eta,P_a)]
 \ \propto\ \frac{\tau_{\mathcal M}(x)}{\tau_0(x)},\qquad
 \tau_0(x)=\prod_j\theta(x-t_j).
\]
The zeros $D_z=\sum_j[z_j]$ of $\tau_{\mathcal M}$ specify the
target positions on the split chart. Pushing multiplication by $\lambda$
forward along $\pi$ recovers the particle matrix on this spectral
line. Its characteristic coefficients are
$(-1)^k H_k(z,Y)\theta(u-k\eta)/\theta(u)$.

\begin{theorem}\label{thm:oval-three-sites}
For the marked oper of Definition~\ref{def:oval-three-ba-oper}, suppose
each cleared proper wedge $\tau_0W_i$ is nowhere zero as a vector
of minors. Let $D_z$ be the target divisor given by the top determinant.
Then the divisor of the $i$th graded oper map is
\[
 \operatorname{div}(\beta_i)=\delta_{i,1}\,T^*D_t+
                                    \delta_{i,N-1}\,D_z .
\]
In rank two the sole oper map has four zeros counted with multiplicity,
and every generically nonzero projection of the cyclic line to a flat
summand has two zeros counted with multiplicity.
\end{theorem}
\begin{proof}
Lemma~\ref{lem:amsreader-ba} makes $\tau_0W_i$ holomorphic in all
coordinates. The hypothesis allows individual projected minors to vanish.
Write $E_i=\operatorname{div}(W_i)$
in $\det V_i$, with $E_0=0$. Then
\[
 E_i=-D_t\ (0<i<N),\qquad E_N=D_z-D_t .
\]
Indeed, clearing the common pole divisor gives a local generator of
each proper determinant line. The class of $\mathcal D^{i-1}s$ in
$V_i/V_{i-1}$ has divisor $E_i-E_{i-1}$. Its pullback is sent by
$\beta_i$ to the class of $\mathcal D^is$, hence
\[
 \operatorname{div}(\beta_i)
     =E_{i+1}-E_i-T^*E_i+T^*E_{i-1}
     =\delta_{i,1}\,T^*D_t+\delta_{i,N-1}\,D_z .
\]
At rank two, $E_1=-D_t$ gives the cyclic line degree $-2$. A nonzero
projection to a flat summand is a section of a line bundle of degree two.
\end{proof}
The sites of the first color are $t_j+\eta$, and those of the last
color are $z_j$. For two particles both sets occur in the same equation
in Figure~\ref{amsframe:spin}.

For $0<i<N$, let $Q_i^+$ be the Pl\"ucker coordinate of $\tau_0W_i$
on the first $i$ summands and $Q_i^-$ the coordinate obtained by
replacing $P_i$ by $P_{i+1}$. Thus $Q_i^+$ measures where the oper
subbundle $V_i$ meets the horizontal $F_{N-i}$. Applying the adjacent-minor identity
\eqref{amsframe:rawqq} to the evaluation matrix gives the difference
$QQ$-system at oval~3,
\begin{equation}
 \label{eq:ers-ba-qq}
 \lambda_{i+1}Q_i^+(x)Q_i^-(x-\eta)
 -\lambda_iQ_i^+(x-\eta)Q_i^-(x)
  =\Lambda_i(x)Q_{i+1}^+(x)Q_{i-1}^+(x-\eta).
\end{equation}
Here $Q_0^+=Q_N^+=1$. We fix the scalar of the top theta section by
$\tau_{\mathcal M}(x)=\tau_0(x)\det[\lambda_a^j\psi_0(x-j\eta,P_a)]$,
with rows $j=0,\ldots,N-1$ and columns in marked order. The boundary factors are $\tau_0(x-\eta)$ at
$i=1$ and $\tau_{\mathcal M}(x)$ at $i=N-1$, multiplied when $N=2$.
The interior factors are one. This identity also checks the regular
flag condition from projected minors. If its right hand side is
nonzero at a zero of $Q_i^+$, the other coordinate $Q_i^-$ is
nonzero there. If this holds at every such zero, the full cleared
Pl\"ucker vector is nowhere zero. A simple admissible zero and its
$+\eta$ translate eliminate $Q_i^-$ and give the geometric root
equations. The individual $\lambda_a$ and $P_a$ vary with the eigenline.
\subsection{An evaluation lemma for the ordinary elliptic ovals}
\label{sec:amsreader-evaluation}
The following proof of the determinant identity applies to both difference and
differential Wronskians. Let $\pi:C\to \mathcal{E}$ be the smooth
normalized characteristic cover of genus $N$, let $P_+$ be the
distinguished pole sheet over the origin, and fix the source spectral
line $\mathcal M_0$ of degree $N-1$. Write
\[
 B_x=\mathcal O_{\mathcal{E}}([x]-[0]),\qquad
 \mathcal L_x=\mathcal M_0\otimes\pi^*B_x .
\]
For a degree-$N-1$ line $\mathcal A$ on $C$, denote by
$\tau_{\mathcal A}(x)$ its determinant theta section. Its vanishing
means $H^0(C,\mathcal A\otimes\pi^*B_x)\ne0$. Concretely, one can
allow sufficiently many poles at $P_+$ to kill $H^1$ and take the
determinant of the map from global sections to their principal parts.
The two vector spaces have the same dimension by Riemann-Roch.
Adding another permitted pole adds one principal-part coordinate to
both sides, giving the same determinant section under the natural
identification. For the split source,
$\tau_0=\tau_{\mathcal M_0}\propto\prod_j\vartheta(x-t_j)$.

\begin{lemma}\label{lem:amsreader-ba}
Take distinct $P_1,\ldots,P_k\ne P_+$ and set
$\mathcal M_k=\mathcal M_0(kP_+-P_1-\cdots-P_k)$. Suppose that on a
dense open subset of the complement of the source theta divisor the sections $b_j(x,P)$
of $\mathcal L_x(kP_+)$, $0\le j<k$, have successive pole orders
$j+1$ at $P_+$, with nonzero leading coefficients independent of $x$
in a fixed pole frame. With compatible frames at the evaluation points,
\[
 \det[b_j(x,P_a)]_{0\le j<k,\,1\le a\le k}
       \ \propto\ \frac{\tau_{\mathcal M_k}(x)}{\tau_0(x)} .
\]
The constant depends on the chosen frames and the ordered points.
\end{lemma}
\begin{proof}
Off the source theta divisor one has $H^0(\mathcal L_x)=
H^1(\mathcal L_x)=0$, since the Euler characteristic is zero.
Thus the principal-part map from $H^0(\mathcal L_x(kP_+))$ to the
space of the $k$ polar coefficients is an isomorphism. The indicated
sections have a triangular matrix in these coordinates, with
constant nonzero determinant. Compare the two exact sequences for
the effective divisors $kP_+$ and $D=P_1+\cdots+P_k$ by writing
\[
 0\longrightarrow \mathcal L_x(kP_+-A)
 \longrightarrow\mathcal L_x(kP_+)
 \longrightarrow\mathcal L_x(kP_+)|_A\longrightarrow0,
 \qquad A\in\{kP_+,D\}.
\]
For $A=D$ the quotient map is evaluation at the $P_a$. Taking the
determinant of cohomology of the two sequences cancels the common
middle term. The quotient of the evaluation determinant by the
principal-part determinant is therefore the stated theta ratio.
The equality extends meromorphically in $x$, retaining the
multiplicities of the theta divisors.
\end{proof}

For eRS let $a(P)$ be the spectral eigenvalue. It takes values in
$\pi^*B_\eta$ and has a simple pole at $P_+$ with regular values at
the other points over zero. Let $\chi(x,P)$ be the unique section
of $\mathcal L_x(P_+)$ with leading pole coefficient one. On the
dense open set where all the translates exist, choose
\[
 b_j(x,P)=a(P)^j\chi(x-j\eta,P).
\]
The identity $B_{x-j\eta}\otimes B_\eta^j\simeq B_x$ explains why
all rows have values in the required common line. If the leading
coefficient of $a$ at $P_+$ is $r$, the leading polar coefficients
are $1,r,\ldots,r^{k-1}$. The lemma therefore gives the shifted
Wronskian, including its extension through an apparent pole of
an individual translated row~\cite{ArchiveECM}.

For eCM use the holomorphic momentum convention with coupling $\nu$.
Write $a(P)$ for the additive eigenvalue and put
$\Gamma(P)=a(P)/\nu+\vartheta'(u)/\vartheta(u)$, $u=\pi(P)$.
On the lifted curve $\Gamma$ has principal part $N/u$ at $P_+$
and is regular on the other sheets over zero. The additive period
of $\Gamma$ compensates the period of $\chi$ in the spectral variable,
so $\psi(x,P)=e^{x\Gamma(P)}\chi(x,P)$ has values in the fixed line
away from $P_+$. Then $b_j=e^{-x\Gamma(P)}\partial_x^j\psi$ is again
a section with leading term $N^j/u^{j+1}$. Its evaluation determinant
is the Wronskian multiplied by $\exp(-x\sum_a\Gamma(P_a))$.
This proves both identities in a common pole normalization.

Finally let $u_a=\pi(P_a)$. In the chosen period frames the evaluated
columns, after exponential stripping in the differential case, have
multipliers $1$ and $e^{2\pi i u_a}$ in $x$. Multiplying either
determinant by a single factor $\tau_0$ therefore produces a
holomorphic degree-$N$ section. In particular the determinant can have
only a simple pole at a simple source site even if several individual
rows have poles. If $s_{k,b}$ are its cleared zeros, comparison of its
$\tau$-multiplier with that of the product of $N$ odd theta functions
gives
\[
 \sum_{b=1}^N s_{k,b}
    =\sum_{j=1}^N t_j+\sum_{a=1}^k u_a\quad\text{in }\mathcal{E} .
\]
For $k=N$, prescribing the target positions specifies the top divisor
and its Abel constraint. Conversely, on the nonspecial chart,
Riemann-Roch gives a single section up to scalar of
$\mathcal M_0(NP_+)\otimes\mathcal M_N^{-1}$, whose degree is $N$.
Its divisor recovers the unordered evaluation points. Ordering them
then supplies the horizontal marking for the smaller minors.

\subsubsection{The spectral line at the pole}
\label{sec:ba-spectral-line}
For both ovals the joint eigenvalues on the permutation space specify
the particle matrix. We explain how the matrix in turn specifies a
line on $C$. We use the matrices of
Sections~\ref{sec:ers-spectral-coefficients} and~\ref{sec:ecm-fixed-ba-oper},
first at the source positions $t_i$. In the variable $u$ the
multiplier of $\Phi(v,u)$ under $u\mapsto u+\tau$ is $e^{-2\pi i v}$.
Thus the matrix acts on $\bigoplus_i B_{-t_i}$ with values twisted by
$B_\eta$ for eRS and with trivial twist for eCM, allowing a simple
pole at zero. Write $e=(1,\ldots,1)^{\mathsf T}$. The two residues are
\[
 \operatorname{Res}_0 L^R
  =\frac{\theta(-\eta)}{\theta'(0)}\,e\,(A_j(t)V_j)_{j=1}^N,
 \qquad
 \operatorname{Res}_0 L=\nu(ee^{\mathsf T}-I).
\]
Here the parenthesis in the first expression is a row. Assume the
first residue has nonzero trace in eRS and $\nu\ne0$ in eCM.
In either case the distinguished eigendirection is $\mathbb C e$
and the residue on its complementary eigenspace is scalar.

We work where the characteristic curve is integral, smooth away from the
pole, with only simple branching over nonzero base points. We also require that the constant
term of the Laurent expansion, compressed to the complementary
eigenspace along $\mathbb C e$, have distinct eigenvalues. These
conditions specify the spectral chart used in both constructions.

\begin{shufflelemma}[The quotient line]
On this chart multiplication by the spectral eigenvalue on the
normalized cover gives the particle matrix on the direct image of a
line $\mathcal M_0$ of degree $N-1$. Its direct image, including
the lattice at zero, is $\bigoplus_i B_{-t_i}$. Every target matrix
on the same level has the corresponding line $\mathcal M$ with
direct image $\bigoplus_i B_{-z_i}$.
\end{shufflelemma}
\begin{proof}
Away from zero, make the bundle a module over the characteristic
algebra by letting the fiber coordinate act by the matrix. The
module has generic rank one by irreducibility and is torsion-free
since its direct image is locally free. Hence it is a line on the
smooth part. Over a simple eigenvalue $a$ its fiber is the quotient
by the image of $aI-L$ in a local trivialization.

Near zero write the matrix as $L(u)$ in a local frame. The two
residue eigenvalues give holomorphic spectral projectors for
$uL(u)$ onto two blocks. On the complementary block subtract the
scalar residue and divide by $u$. The resulting holomorphic matrix
has simple spectrum at zero by the compression hypothesis. Its
projectors split this block into holomorphic line summands. Together
with the distinguished summand these give the lattice on the
$N$ unramified branches of the normalization, preserving the original
direct image. The finite eigenvalues after subtraction are read
from the branches of the characteristic equation. Thus the same
argument applies to every target matrix with this equation and the
displayed residue type. Finally $\chi(\mathcal M_0)=0$ by the split
direct image, so $\deg\mathcal M_0=g(C)-1=N-1$, and likewise for
$\mathcal M$.
\end{proof}

The quotient convention matters at ramification. For
$L=\left(\begin{smallmatrix}0&1\\u&0\end{smallmatrix}\right)$
and $u=a^2$, the row $(a,1)$ identifies the quotient with the local
ring. It sends the right eigenvector $(1,a)^{\mathsf T}$ to $2a$.
The comparison from the right eigenline therefore vanishes at the
branch point. We use the quotient line throughout Abel inversion.

Conversely, suppose $\operatorname{div}\tau_{\mathcal M}=\sum_i[z_i]$
is reduced. Then $\pi_*\mathcal M$ has degree zero and is semistable.
Indeed a positive-degree subbundle would have a section after every
degree-zero twist by Riemann-Roch, forcing $\tau_{\mathcal M}$ to
vanish identically. The $N$ zeros supply maps from the distinct
$B_{-z_i}$ into this bundle. Their sum is an isomorphism. Inductively
the preceding summands form a saturated degree-zero subbundle by
semistability, and the next line maps nontrivially to the quotient
since distinct degree-zero lines have no maps between them.

In this splitting the eCM residue plus $\nu I$ has rank one with
diagonal entries $\nu$, since each diagonal function has just one
possible simple pole. Diagonal conjugation thus brings this rank-one
matrix to $\nu ee^{\mathsf T}$. The off-diagonal entries of $L$
are fixed by their residues in nontrivial degree-zero lines and the
diagonal constants are the momenta. For eRS assume all
$B_{\eta-z_i+z_j}$ are nontrivial and the $A_j(z)$ are nonzero.
Again the residues determine the entries. No row or column of the
rank-one residue can vanish, since the determinant is generically
nonzero. Normalize its image to $\mathbb C e$ by diagonal conjugation.
The common row then recovers $Y_j$ by the displayed residue formula,
giving precisely $L^R(u;z,Y)$.

\par\smallskip\noindent\textbf{Nonemptiness of the spectral chart.}
For $N\ge2$ we exhibit simple branching by letting the coupling
approach zero with the positions fixed and distinct. Put $u=\nu s$
in eCM and $u=\eta s$ in eRS. For finite $s\ne0$ the limiting
matrices and their characteristic equations are
\[
 \begin{array}{lll}
 \operatorname{diag}(h_i)+(ee^{\mathsf T}-I)/s,
    &s=\displaystyle\sum_i\frac{1}{b-h_i},& b=a+1/s,\\[6pt]
 \operatorname{diag}(V_i)-eV^{\mathsf T}/s,
    &s=-\displaystyle\sum_i\frac{V_i}{b-V_i},& b=a .
 \end{array}
\]
These formulas follow by the rank-one determinant identity. The
first rational map has $2N-2$ distinct simple branch values off
$0,\infty$ for a suitable real choice of the $h_i$. Indeed, starting
with one pole, adjoin $h_N=R$ large. The old critical points persist
and two new ones have $b/R$ approaching the two distinct roots of
\[
 (N-1)/y^2+1/(y-1)^2=0 .
\]
Their critical values are conjugate and nonreal, since the sum of
simple fractions sends the upper half-plane to the lower one. Both
tend to zero, away from the old values, and the count exhausts
Riemann-Hurwitz. For the second map set $V_i=1+\delta h_i$ and
$b=1+\delta y$. Then $-\delta s$ converges to the first map in $y$,
so the same property holds for small nonzero $\delta$.

Each simple branch value persists for small nonzero coupling by
the implicit function theorem applied to the characteristic equation
and its $a$-derivative. The discriminant is a meromorphic section
of a degree-zero line, with only a possible pole at zero. The two
residue blocks already bound its pole order by $2N-2$, since only
differences involving the distinguished eigenvalue can diverge.
Thus the $2N-2$ simple zeros exhaust the divisor. Equality in the pole
bound forces distinct eigenvalues of the compressed finite part.
Simple discriminant zeros give smooth simple branching away from zero.
A component of degree $d$ missing $P_+$ would in eCM give a trace
with sole residue $-d\nu$, which is impossible. In eRS it would
give a nonzero holomorphic product of eigenvalues in $B_\eta^d$,
also impossible for generic $\eta$. Hence the cover is connected
and Riemann-Hurwitz gives genus $N$.

\subsubsection{Regular markings and target positions}
\label{sec:ba-regular-marking}
\begin{shufflelemma}[Regularity on the fixed-position fiber]
Fix a source on the preceding spectral chart with distinct sites.
For general target positions every particle solution on this level
has a unique unordered Abel divisor of $N$ distinct regular points.
For any ordering, the vector of cleared minors of each size $k<N$
is nowhere zero.
\end{shufflelemma}
\begin{proof}
For each $x$ and $k\ge1$ we have
\[
 h^1(C,\mathcal L_x(kP_+))=0,\qquad h^0(C,\mathcal L_x(kP_+))=k .
\]
Off the source this follows by the split direct image. At $x=t_j$
only the trivial $j$th summand contributes to $H^1(\mathcal L_x)$.
A principal part at $P_+$ projects along $e$ to a nonzero simple
principal part in that summand. Its connecting class is nonzero
by the residue theorem on $\mathcal E$. Allowing this pole kills
$H^1$, and Riemann-Roch gives the dimension.

For a reduced marking $D=\sum_aP_a$ away from the pole, apply
Lemma~\ref{lem:amsreader-ba} to each $k$-element subset. The cleared
minors are proportional to the respective theta numerators, including
at a source site by continuation. Thus their simultaneous vanishing
at $x$ means that evaluation of the above $k$-dimensional space on
all of $D$ has rank less than $k$, or
\[
 H^0(C,\mathcal L_x(kP_+-D))\ne0 .
\]
As $x$ varies, the exceptional classes of $\mathcal M_0(kP_+-D)$
lie in $W_{k-1}(C)+\pi^*\operatorname{Pic}^0(\mathcal E)$, where
$W_{k-1}(C)$ is the Abel image of effective divisors of degree $k-1$.
This sum has dimension at most $k<N$.

The map $C^{(N)}\to\operatorname{Pic}^{N-1}(C)$ taking $D$ to
$\mathcal M_0(NP_+-D)$ is proper and birational by Riemann-Roch
and generic nonspeciality in degree $g(C)$. Thus the lines failing
uniqueness or the preceding conditions lie in a closed subset of
dimension at most $N-1$. We can also exclude repeated points and
points in any fixed finite forbidden set, including ramification
points and the zeros and poles of the eRS eigenvalue.

Where $\tau_{\mathcal M}$ is not identically zero, its divisor
defines an algebraic map to $\operatorname{Sym}^N\mathcal E$ by
the determinant of cohomology in families. Its degree as a divisor
is constant and equals $N$ at the split source. The map is defined
on every target line with distinct positions by the split direct
image. The closure of the image of the exceptional lines in this
domain has dimension at most $N-1$. General target positions avoid
it on every sheet at once.
\end{proof}
This regularity concerns the whole vector of minors. Simplicity
and separation of the zeros of individual projections remain
hypotheses in the Bethe equations.

\subsection{The Bethe equations of the evaluated flag}
\begin{corollary}\label{cor:oval-three-bethe}
Put $Q_i=Q_i^+$ and $T(x)=x-\eta$. At a simple zero $s$ of $Q_i$
where the denominator below is nonzero, the marked flag satisfies
\[
 \frac{\lambda_{i+1}}{\lambda_i}\frac{Q_i(s+\eta)}{Q_i(s-\eta)}
 =-\frac{\Lambda_i(s+\eta)Q_{i+1}(s+\eta)Q_{i-1}(s)}
          {\Lambda_i(s)Q_{i+1}(s)Q_{i-1}(s-\eta)} .
\]
\end{corollary}
\begin{proof}
At $x=s$ only the second term on the left of \eqref{eq:ers-ba-qq}
survives. At $x=s+\eta$ only the first survives. Cross-multiplication
eliminates $Q_i^-(s)$ and gives the displayed equation.
\end{proof}
For $N=2$ one has $Q_0=Q_2=1$ and
$\Lambda_1(x)=\tau_0(x-\eta)\tau_{\mathcal M}(x)$. Thus both prescribed
position divisors enter a single root equation. The ratio
$\lambda_2/\lambda_1$ is the ratio of spectral values at the two
marked evaluation points determined by Abel inversion on the
nonspecial chart. In product theta frames this is the four-site
equation of Felder and Varchenko \cite[Theorem~4]{FVB}. Our $\eta$
is their full step. Take the four fundamental evaluation points
$t_1,t_2,z_1-\eta,z_2-\eta$ and choose their Bloch exponent $c$
so that $e^{2\eta c}=\lambda_1/\lambda_2$. The factor of $Q_1$
associated with the root $s$ contributes
$\theta(\eta)/\theta(-\eta)=-1$ in the corollary. Their Bethe vectors
are functions of a Cartan variable with values in the six-dimensional
zero-weight space of four fundamental spins. Here the two-site
permutation space has dimension two, and the spectral line determines
the multiplier after the evaluation points have been ordered.
\subsection{The particle matrix and its spectral coefficients}
\label{sec:ers-spectral-coefficients}
Use the odd theta function with periods $1,\tau$ in its argument and set $\Phi(v,u)=\theta'(0)\theta(v+u)/(\theta(v)\theta(u))$. For positions $z_j$ put
\[
 A_j=\prod_{k\ne j}\frac{\theta(z_j-z_k+\eta)}{\theta(z_j-z_k)},\qquad
 L^{R}_{ij}(u)=\frac{\theta(-\eta)}{\theta'(0)}
              \Phi(z_i-z_j-\eta,u)A_jY_j .
\]
The diagonal entry is $\theta(u-\eta)A_iY_i/\theta(u)$. The Frobenius elliptic Cauchy determinant~\eqref{eq:amsreader-frobenius} on a subset $I$ of size $k$ gives
\[
 \det L^{R}_{I,I}(u)=\frac{\theta(u-k\eta)}{\theta(u)}
 \prod_{i\in I,j\notin I}\frac{\theta(z_i-z_j+\eta)}{\theta(z_i-z_j)}\prod_{i\in I}Y_i.
\]
Indeed taking $x_i=z_i$, $y_j=z_j+\eta$ in the Cauchy identity gives the center argument $u+\sum_{i\in I}(x_i-y_i)=u-k\eta$. The diagonal Cauchy denominators cancel the prefactor. Each internal pair contributes the inverse of its two factors in $A_iA_j$, so only the boundary of $I$ survives. Summation with signs $(-1)^ka^{N-k}$ yields the full polynomial in $a$. At rank two, with $x=z_1-z_2$, let $A=\theta(x+\eta)/\theta(x)$ and $B=\theta(x-\eta)/\theta(x)$. Fixing $H_1=S$, $H_2=P$ gives
\[
 A Y_1^2-SY_1+BP=0,\quad Y_2=P/Y_1,\qquad
 \det(aI-L^R)=a^2-a S\frac{\theta(u-\eta)}{\theta(u)}
                         +P\frac{\theta(u-2\eta)}{\theta(u)}.
\]
The first equation gives the two-sheeted fixed-position fiber.
Off $S^2=4ABP$ each solution defines a matrix and hence its own
quotient line $\mathcal M$ on the common cover
(Section~\ref{sec:ba-spectral-line}). The two marked points are
the zeros of a section of $\mathcal M_0(2P_+)\otimes\mathcal M^{-1}$
on the nonspecial chart.
\par\smallskip\noindent\textbf{The Felder permutation model and the fixed-position spectrum.}
Fix the same $z,t,V,\tau,\eta$ for the entire spectral problem. Work
on the $N!$-dimensional sector of $(\mathbb C^N)^{\otimes N}$ in which
each color occurs once. Put $K_{aa}=V_a^{-1}$ and let
$R_{ij}=R_{ij}(z_i-z_j,\eta,-t)$ be Felder's unitary face matrix.
The commuting observables in this normalization are the inverses
of the cyclic site transports,
\begin{equation}
 \label{eq:felder-permutation-observables}
 Y_i^{\rm op}=R_{i,i+1}^{-1}\cdots R_{i,N}^{-1}(K^{(i)})^{-1}
                   R_{i,1}^{-1}\cdots R_{i,i-1}^{-1}.
\end{equation}
The shift produced by a third distinct color leaves the difference of
the two interacting color coordinates fixed. Thus dynamical
Yang-Baxter becomes the unshifted identity on this sector, and
unitarity and the common twist give commutativity. With
$u=t_a-t_b$, $v=z_i-z_j$ and
$\phi(v,u)=\theta'(0)\theta(v+u)/(\theta(v)\theta(u))$,
the diagonal and exchange entries in row $(a,b)$ of $R_{ij}^{-1}$ are
$\phi(u,\eta)/\phi(v,\eta)$ and $-\phi(u,-v)/\phi(v,\eta)$.
To match Chalykh's classical substitution, use
\[
 x_i=t_{\sigma(i)},\quad e^{\beta p_{\epsilon_i}}=V_{\sigma(i)},
 \quad \xi_i=z_i,\quad \mu=-\eta,\quad
 b=\epsilon_1+\cdots+\epsilon_k
\]
in the permutation row $\sigma$. Here $\sigma_\mu(u)=\phi(u,-\mu)$
in the notation of \cite[Eqs.~(6.11), (6.14), (6.15), (6.21)]{Ch}.
With $a=\sigma(i)$ and $b'=\sigma(j)$ the reflection exchanges
these two colors. The normalized factor is precisely
$(\phi(u,\eta)-\phi(u,-v)s_{ij})/\phi(v,\eta)$ with
$u=t_a-t_{b'}$, $v=z_i-z_j$. Thus the classical normalized
Cherednik translations act by~\eqref{eq:felder-permutation-observables}.
The minuscule sum has $k(N-k)$ crossing factors
$\sigma_{-\eta}(v)=\theta'(0)\theta(v+\eta)/(\theta(\eta)\theta(v))$
per term. Dividing out $(\theta'(0)/\theta(\eta))^{k(N-k)}$
gives $H_k(z,Y^{\rm op})$. By \cite[Proposition~6.13(iii)]{Ch}
this is diagonal and independent of $z$. For each row separately
set $z_i=t_{\sigma(i)}$. Every crossing in that row has diagonal
entry one and exchange entry zero, so the diagonal value is
$H_k(t,V)$ in every row. For $k=N$ the same identity follows
directly by unitarity from the product of all transports.

At $\eta=0$ the transports act diagonally by permuted tuples of the
$V_a$. A generic linear combination separates these tuples, so that
simplicity persists on a generic open set. The level polynomials have
degrees $1,\ldots,N$. Their leading forms have no common projective
zero: for a proposed support $I$, the leading form of degree $|I|$
has precisely one nonzero monomial. B\'ezout therefore gives $N!$
points counted with multiplicity. The $N!$ distinct joint eigenvalue
tuples realize every point on the generic reduced fiber.

For $N=3$ the transports act in dimension six. Their three commutators
and the three characteristic coefficients can be evaluated directly on
the six color permutations.

\input{sections/ers-prym}

\subsubsection{From marked Bethe roots to a Felder permutation eigenline}
\label{sec:ers-marked-eigenlines}
\begin{definition}
For fixed representation, sites, twists and boundary conditions, let
$\mathcal B\subset\operatorname{End}(\mathcal H)$ be the commutative
algebra generated by the site transports. For a character
$\chi:\mathcal B\to\mathbb C$, its joint eigenspace is
\[
 \mathcal H_\chi=\{v\in\mathcal H\mid Bv=\chi(B)v
                  \text{ for every }B\in\mathcal B\}.
\]
On the simple spectrum this is a line. Write $e_\chi$ for the
projection onto this line along the other joint eigenlines.
\end{definition}

Apply this definition to \eqref{eq:felder-permutation-observables}.
On the nonspecial chart, the particle point of $\mathcal H_\chi$
determines an unordered Abel divisor on the normalized spectral curve.
Choose an ordering for each divisor and fix the local frames of the
minors. If $Q_{i,\chi}(x)$ is the resulting proper Baker-Akhiezer
Wronskian, one can form the diagonal operator
\[
                 \sum_\chi Q_{i,\chi}(x)e_\chi .
\]
This formula uses the solved spectral problem. Can a trace in an
auxiliary representation construct the same functions from the fixed
site data, with their period multipliers and their dependence on the
ordering? A Bethe-vector construction would give a complementary answer
by recovering the eigenline from admissible roots and identifying which
markings give the same line.

The four-site comparison following Corollary~\ref{cor:oval-three-bethe}
provides a two-particle test. A reduction of the dynamical evaluation
modules must recover both permutation eigenlines and their individual
transport eigenvalues for the same input data. For general $N$, the
source and target divisors in \eqref{eq:ers-ba-qq} occur at opposite
ends of the Dynkin diagram, and there are $N$ roots of each simple
color. These counts suggest testing $N$ vector and $N$ dual vector
elliptic evaluation modules. The required comparison must intertwine
the site operators and recover the marked Wronskians of all $N!$
generic eigenlines. Its limit as the step tends to zero is constrained
by the normalization in Section~\ref{sec:diamond-transport-limit}.
\subsection{Two elliptic Picard problems in rank two}
\label{sec:amsreader-picard}
The same Kronecker function occurs in the dynamical transfer matrix and
in the ordinary Ruijsenaars Lax matrix. The two uses of this kernel
can be distinguished by identifying the curve on which the unknown
line bundle lives. The distinction is visible in two particles, before
any limiting procedure.

First take the determinant-one difference oper of oval~2 on
$\mathcal{E}=\mathbb C/(\mathbb Z+\tau\mathbb Z)$ with translation
$t_\gamma(v)=v+\gamma$. A fixed invariant line $F$ and a cyclic
line $L$ have intersection divisor $D_B$ and oper divisor $D_{\rm op}$.
The maps defining these divisors give
\[
 \mathcal O(D_B)=L^{-1}\otimes F^{-1},\qquad
 \mathcal O(D_{\rm op})=L^{-1}\otimes(t_\gamma^*L)^{-1}.
\]
Equality denotes isomorphism of line-bundle classes. For a lift
preserving $F$ holomorphically and invertibly, a nontorsion translation
forces $\deg F=0$. Indeed $[t_\gamma^*F\otimes F^{-1}]=-\deg(F)[\gamma]$
in the Abel group of $\mathcal{E}$. Take two sites of weight one at $\xi_1,\xi_2$.
The degree-two oper divisor gives $\deg L=-1$, and the first equality gives a single Bethe point
$s$. Eliminating $L^{-1}$ between the two formulas yields
\[
 F^{-2}=\mathcal O(2D_B-D_{\rm op})\otimes L\otimes(t_\gamma^*L)^{-1}.
\]
In the convention $P_\lambda=\mathcal O_{\mathcal{E}}([-\lambda]-[0])$
the point specifying this root line is therefore
\[
 \lambda_{\rm root}=\xi_1+\xi_2+\gamma-2s\qquad\text{in }\mathcal{E} .
\]
The term $\gamma$ in this expression comes from translation of a
degree-minus-one line. In particular it persists even when both site
weights are fundamental. A Cartan lift $F=P_a$ satisfies
$-2a=\lambda_{\rm root}$, so up to four choices of $a$ determine the
same root line~\cite{KZrank}.

To obtain the dynamical coefficients, take the rigidified Poincar\'e
line on $\mathcal{E}_v\times\widehat{\mathcal{E}}_\lambda$, where $\widehat{\mathcal{E}}=\operatorname{Pic}^0(\mathcal{E})$.
Its restriction to each $\lambda$ has the meromorphic section
\[
 \Phi(v,\lambda)=\frac{\vartheta'(0)\vartheta(v+\lambda)}
                       {\vartheta(v)\vartheta(\lambda)}
 \, ,\qquad \operatorname*{res}_{v=0}\Phi(v,\lambda)=1,
 \quad [\lambda]\ne0 .
\]
The residue fixes the section uniquely because a nontrivial flat line
on $\mathcal{E}$ has no holomorphic sections. Translation $v\mapsto v+\tau$
multiplies $\Phi$ by $e^{-2\pi i\lambda}$. Translation
$\lambda\mapsto\lambda+\tau$ multiplies it by $e^{-2\pi iv}$.
These two laws allow the Bethe point $s$ to remain fixed as $\lambda$
varies through the base of the universal family.

In this two-site problem the cancellation of the unwanted transfer
term requires equality of meromorphic functions throughout the $\lambda$-curve,
\begin{align*}
 \frac{\vartheta(s-\xi_1-\gamma)\vartheta(s-\xi_2-\gamma)}
      {\vartheta(s-\xi_1)\vartheta(s-\xi_2)}
 \frac{\vartheta(\lambda+\gamma)}{\vartheta(\lambda-\gamma)}
 \frac{g(\lambda)}{g(\lambda+2\gamma)}=1 .
\end{align*}
The two evaluations of $g$ are separated by the two weight steps of
the diagonal transfer terms. For $g(\lambda)=e^{c\lambda}\vartheta(\lambda-\gamma)$
the last two quotients multiply to $e^{-2\gamma c}$. The remaining
equation sets the site quotient equal to $e^{2\gamma c}$. Thus $c$ fixes
the Bloch framing, $s$ selects a Bethe solution, and $\lambda$ is
still the argument of the meromorphic quantum state. The class
$\lambda_{\rm root}$ specifies the pullback of this family to the
chosen oper~\cite{FVB,KZrank}.

Now fix the ordinary eRS positions $z_1,z_2$ and conserved values
$H_1=S$, $H_2=P\ne0$. Denote the spectral variable on the base
by $u$ and the fiber eigenvalue by $a$. Clearing the scalar theta
denominator in the characteristic pencil gives
\[
 \vartheta(u)a^2-S\vartheta(u-\eta)a+P\vartheta(u-2\eta)=0 .
\]
Its discriminant in this frame is
\[
 \mathfrak d(u)=S^2\vartheta(u-\eta)^2
      -4P\vartheta(u)\vartheta(u-2\eta).
\]
Both terms are sections of the same degree-two theta line. At a
generic level their difference has two simple zeros away from $0$ and
$2\eta$, where the leading and trailing coefficients vanish. Homogenizing
the quadratic shows that the sheet with $a=\infty$ over $u=0$
is regular when $S\vartheta(-\eta)\ne0$. It follows that the
normalized double cover $\pi:C\to \mathcal{E}$ has two simple branch points.
The Riemann-Hurwitz formula gives $2g(C)-2=2$, hence $g(C)=2$.
Both momentum tuples on the generic fixed-position fiber thus give
the same genus-two curve $C$.

The line to reconstruct now belongs to $\operatorname{Pic}^{1}(C)$.
On the regular split locus its direct image is the sum of the two
flat position lines, and multiplication by $a$ on that direct image
is the particle matrix. If $\mathcal M_0$ is the source line and
$P_+$ the pole sheet over zero, the Abel inverse asks for
\[
 P_1+P_2\in C^{(2)},\qquad
 \mathcal O_C(P_1+P_2)=
       \mathcal M_0(2P_+)\otimes\mathcal M^{-1}.
\]
The right side has degree two. On a genus-two curve Riemann-Roch
gives exactly one section up to scale whenever this line differs
from $K_C$. Its zeros recover the unordered pair. Ordering them
gives the two evaluations used in the flag~\cite{ArchiveECM}.
On the other hand the fixed-position Hamiltonian equations
amount, without choosing a sheet ordering, to the simple quadratic
\[
 A Y_1^2-SY_1+BP=0,\qquad Y_2=P/Y_1,\qquad
 A=\frac{\vartheta(z_1-z_2+\eta)}{\vartheta(z_1-z_2)},\quad
 B=\frac{\vartheta(z_1-z_2-\eta)}{\vartheta(z_1-z_2)} .
\]
Here $P$ fixes the determinant, and each momentum tuple gives its
own spectral line and Abel divisor. Interchanging the two markings of
one Abel divisor is a separate operation.

The norm map gives a further intrinsic comparison. On the smooth
double cover,
\[
 \det\pi_*\mathcal M=\operatorname{Nm}_{C/\mathcal{E}}(\mathcal M)
                  \otimes\det\pi_*\mathcal O_C .
\]
Fixing the determinant of the direct image thus fixes the norm of
$\mathcal M$. The connected kernel of the norm on
$\operatorname{Pic}^0(C)$ has dimension $g(C)-g(\mathcal{E})=1$. It is the
Prym variety of the cover. Prescribing the individual summands of
the direct image imposes the additional fixed-position condition.
If one tensors $\mathcal M$ by the pullback of the universal flat
line $P_\lambda$, its norm changes by $P_\lambda^{\otimes2}$.
Consequently such pullbacks preserve a chosen norm only at
two-torsion points. This calculation separates the continuous
dynamical parameter on $\widehat{\mathcal{E}}$ from the choice of a spectral
line of given norm on $C$, even though both families have one
complex dimension in this example.

\subsection{The nodal and differential limits to ovals 5 and 6}
\label{sec:limit-3-5}
For $3\to5$ let $p=e^{2\pi i\tau}\to0$ with $X_i=e^{2\pi i z_i}$,
$t=e^{2\pi i\eta}$ and $Y_i$ fixed. Each factor in $H_k$ becomes
\[
 \frac{\sin\pi(z_i-z_j+\eta)}{\sin\pi(z_i-z_j)}
 =t^{-1/2}\frac{tX_i-X_j}{X_i-X_j}.
\]
The chosen lift of $\eta$ fixes the half-power. The normalized
spectral factor $\theta(u-k\eta)/\theta(u)$ in a $k$th principal
minor tends to $\sin\pi(u-k\eta)/\sin\pi u$. At the point
$e^{2\pi iu}=0$ of the normalized nodal curve its value is $t^{k/2}$.
The resulting characteristic coefficients are those of tRS in oval~5
at $q=t^{-1}$, $\xi_i=X_i$, $p_i^{(5)}=t^{1-N/2}Y_i$.
At the level of marked flags the nodal limit also retains the gluing
of the spectral line above the node. Comparison of a proper
Baker-Akhiezer minor with a polynomial minor uses this marking.

On $3\to6$ keep the elliptic curve fixed, set $\eta=\nu\epsilon$ and
write $\zeta_A(v)=\theta'(v)/\theta(v)$. Use superscripts $R,C$ for the
eRS and eCM coordinates. For the marked comparison set
$u_R=-u_C$, $x_R=-x_C$, $z_j^C=-z_j^R$ and $t_j^C=-t_j^R$,
preserving the order of both site tuples. On the holomorphic chart take
$Y_j=\exp\{\epsilon[p_j-\nu\sum_{k\ne j}\zeta_A(z_j^R-z_k^R)]\}$.
Then $A_jY_j=1+\epsilon p_j+O(\epsilon^2)$ and
\[
 \frac{L^R(-u_C;z^R,Y)-I}{\epsilon}-\nu\zeta_A(u_C)I
 \longrightarrow L^C(u_C;z^R,p)^{\mathsf T}
                  =L^C(u_C;z^C,p).
\]
Here $L^C_{ii}=p_i$ and $L^C_{ij}=\nu\Phi(z_i-z_j,u_C)$ for $i\ne j$.
The diagonal limit follows from the odd theta quotient, and the
off-diagonal limit uses $-\Phi(v,-u)=\Phi(-v,u)$.
The source matrix has the same limit with $(t^R,h)$ in place of
$(z^R,p)$, choosing the source momenta by the same exponential formula.

The normalized pencil in this display differs from the reflected
eRS pencil by an affine change of its eigenvalue and a nonzero
scalar. It therefore uses the same cokernel line for $\epsilon\ne0$.
Work on a smooth spectral family with regular ordered evaluation
points, a continuing distinguished pole sheet and compatible local
pole frames. Spectral inversion $\iota:u_C\mapsto -u_C$ pulls back
$B_{x_R}$ to $B_{-x_R}=B_{x_C}$ as rigidified lines. It pulls back the
split source and target summands $B_{-t_j^R}$ and $B_{-z_j^R}$ to
$B_{-t_j^C}$ and $B_{-z_j^C}$, respectively. Off the source divisor, the
spaces of sections with the prescribed simple pole form a line in the
family by cohomology and base change. Normalization by the pole
coefficient then gives the stripped eCM sections at $\epsilon=0$.
The $x$-multipliers $(1,e^{2\pi i u_a^R})$ of the stripped eRS
column pull back to $(1,e^{-2\pi i u_a^R})=(1,e^{2\pi i u_a^C})$.

At a regular limiting point $P_a$ over $u_a^C$, the reflected eRS
eigenvalue in the compatible frame is
\[
 \lambda_{R,a}=1+\eta\gamma_a+O(\eta^2),\qquad
 \gamma_a=\frac{\lambda_{C,a}}{\nu}+\zeta_A(u_a^C).
\]
The eRS inverse transport $x_R\mapsto x_R-\eta$ becomes
$x_C\mapsto x_C+\eta$ with this same multiplier. For
$\mathsf T_af(x_C)=\lambda_{R,a}f(x_C+\eta)$ the row operator
$\eta^{-j}(\mathsf T_a-1)^j$ tends to $(\partial_{x_C}+\gamma_a)^j$.
These row operations give the exponential-stripped Wronskians at
oval~6. On the chart where the limiting proper rows have their
prescribed ranks, they give the differential oper flag as well.
Section~\ref{sec:diamond-transport-limit} treats the finite site
transports in their own fixed site convention.

\subsection{Quantizing the elliptic Ruijsenaars particles}
\label{sec:quantum-3}
Let the particle positions $X_i=e^{2\pi i z_i}$ vary and write $p=e^{2\pi i\tau}$.
Quantization in these coordinates sends a momentum to a shift
$(T_i f)(X)=f(X_1,\ldots,q_sX_i,\ldots,X_N)$.
Thus $T_iX_j=q_s^{\delta_{ij}}X_jT_i$. The interaction $t=e^{2\pi i\eta}$
and the shift $q_s$ are independent. A meromorphic wavefunction may be written
in a local trivialization on the multiplicative cover, where the shifts also
act on its Bloch prefactor. Put $\Theta_p(v)=(v;p)_\infty(p/v;p)_\infty$,
where $(v;p)_\infty=\prod_{k\ge0}(1-p^kv)$. In the Macdonald normalization,
with every shift ordered to the right, the commuting operators are
\begin{equation}
 \mathsf D_r(p)=t^{\binom r2}\!
 \sum_{|I|=r}\!
 \prod_{i\in I,\ j\notin I}
 \frac{\Theta_p(tX_i/X_j)}{\Theta_p(X_i/X_j)}
 \prod_{i\in I}T_i,\qquad 1\le r\le N .
 \label{eq:quantum-ers-family}
\end{equation}
Ruijsenaars' elliptic identities give $[\mathsf D_r,\mathsf D_s]=0$
\cite{QEllRuij}. The joint spectral problem is $\mathsf D_r\Psi=E_r\Psi$.
Here $\mathsf D_N=t^{\binom N2}\prod_i T_i$ measures the center-of-mass
character. Freezing the shifts to commuting multiplicative momenta recovers
the subset symbols of the classical Hamiltonians, up to the scalar chosen
for each $r$. The degeneration $p\to0$ sends each coefficient factor to
$(1-tX_i/X_j)/(1-X_i/X_j)$ and gives the trigonometric Macdonald family.

For a partition $\lambda$ of length at most $N$, let $P_\lambda$ be its
monic Macdonald polynomial in $N$ variables. At $p=0$ the spectral tuple
is $E_r(0)=e_r(t^{N-1}q_s^{\lambda_1},\ldots,q_s^{\lambda_N})$.
For $0<|q_s|<1$ and $t^k\notin q_s^{\mathbb Z}$, $1\le k<N$,
Langmann-Noumi-Shiraishi construct symmetric joint eigenfunctions
$P_\lambda(X;p)=P_\lambda(X)+O(p)$ and eigenvalues holomorphic near $p=0$.
The wavefunctions converge near the unit torus for sufficiently small $|p|$.
They also construct an asymptotically free branch with generic multiplicative
spectral parameters $s_i$, in the chamber where $|X_{i+1}/X_i|$ and
$|pX_1/X_N|$ are sufficiently small and $s_j/s_i\notin q_s^{\mathbb Z}$
for $i<j$ \cite[Thms.~2.3, 2.7]{QEllLNS}. The choice of chamber or symmetry
condition is part of specifying a spectral problem. Section~\ref{sec:mirror-ers-schur}
constructs a wave that also solves the pencil of oval~2 at $t=q_s$.
At generic coupling, Section~\ref{sec:mirror-ers-label-transform}
compares the polynomial bases in rank two.
Corollary~\ref{cor:ers-ordinary-chamber-rank} gives the obstruction
for a common wave with the usual chamber expansion in any rank.

There is a short way to read the eigenvalue from the wavefunction in the
convention of \eqref{eq:quantum-ers-family}. Put
$x^0=(t^{N-1},t^{N-2},\ldots,1)$.
Assume the eigenfunction is regular at all the shifted evaluation points
and nonzero at $x^0$, and that the denominators are regular.
If $i\in I$ with $i>1$ and $i-1\notin I$, the numerator for $(i,i-1)$
is $\Theta_p(1)=0$. Only $I=\{1,\ldots,r\}$ survives. Its coefficient
telescopes to give
\begin{equation}
 E_r=t^{\binom r2}
 \prod_{i=1}^r\frac{\Theta_p(t^{N-i+1})}{\Theta_p(t^{r-i+1})}
 \frac{\Psi(q_sx^0_1,\ldots,q_sx^0_r,x^0_{r+1},\ldots,x^0_N)}{\Psi(x^0)} .
 \label{eq:quantum-ers-specialization}
\end{equation}
This proves the specialization formula for any joint eigenfunction satisfying
these evaluation hypotheses. It is the wavefunction ratio in
\cite[(1.9)]{QUpInoz} and \cite[Theorem~3.10]{IntroReview}, in the present scalar normalization and
$\mathrm{GL}(N)$ coordinates. Removing the overall power of $\prod_i X_i$
gives the corresponding central-character convention.

For example, when $N=2$ a state $X_2^L f(v)$, $v=X_1/X_2$, has
$E_2=tq_s^L$. Its first equation reads
\[
 \frac{\Theta_p(tv)}{\Theta_p(v)}f(q_sv)
 +q_s^L\frac{\Theta_p(t/v)}{\Theta_p(1/v)}f(q_s^{-1}v)=E_1 f(v).
\]
Setting $v=t$ kills the second shift. For $L=0$, $p=0$ the constant
solution gives $E_1=1+t$, in agreement with the empty partition.
For $p\ne0$ the specialization determines the energy once the
normalized function is known.

\subsubsection{Stationary eigenfunctions and finite-dimensional specializations}
Write $Q=q_s$, $\phi=(1,0,\ldots,0,-1)$ and let $\lambda$ be a
dominant integral $\mathrm{GL}(N)$ weight. A determinant twist extends
the polynomial normalization to symmetric Laurent polynomials. The
stationary eigenpair has the expansions
\[
 \begin{aligned}
 \Psi_\lambda(X;p)&=P_\lambda(X;Q,t)+\sum_{j\ge1}p^j F_{\lambda,j}(X),\\
 E_{r,\lambda}(p)&=e_r(t^{N-1}Q^{\lambda_1},\ldots,Q^{\lambda_N})
                       +\sum_{j\ge1}p^j\epsilon_{r,\lambda,j}.
 \end{aligned}
\]
In the normalization of \cite[Prop.~2.1, Thms.~2.2--2.3]{QEllLNS}
the coefficient of the monomial symmetric function $m_\lambda$ in each
$F_{\lambda,j}$ vanishes. A monomial of dominant weight $\mu$ can occur
only if $|\mu|=|\lambda|$ and $\mu\le\lambda+j\phi$ in dominance
order. Thus each coefficient has finite Laurent support. For a
partition $\lambda$, $(X_1\cdots X_N)^jF_{\lambda,j}$ is a
polynomial. Homogeneity gives the exact central eigenvalue
$E_{N,\lambda}=t^{\binom N2}Q^{|\lambda|}$.

To compute the first correction, write
$\mathsf D_r(p)=\sum_{j\ge0}p^j\mathsf D_{r,j}$. Let $L_\lambda$
extract the coefficient of $P_\lambda$ in the Macdonald basis and
rescale the wave by a scalar series so that $L_\lambda\Psi_\lambda=1$.
With $F_{\lambda,1}$ now in this normalization, projection of the
first-order equation gives
\[
 \epsilon_{r,\lambda,1}=L_\lambda(\mathsf D_{r,1}P_\lambda),\qquad
 (\mathsf D_{r,0}-E_{r,\lambda}(0))F_{\lambda,1}
       =(\epsilon_{r,\lambda,1}-\mathsf D_{r,1})P_\lambda .
\]
For $N=2$, $\lambda=0$, the product for $\Theta_p$ gives
$\mathsf D_{1,1}1=C(v+1+v^{-1})$, where
$C=-(t-1)^2(t+1)/t$ and $v=X_1/X_2$. Since
$P_{(1,-1)}=v+v^{-1}+(1+Q)(1-t)/(1-Qt)$, we obtain
\begin{equation}\label{eq:ers-empty-partition-energy}
 E_{1,0}(p)=1+t-
 p\,\frac{(t-1)^2(t+1)(t-Q)}{t(1-Qt)}+O(p^2),
 \qquad E_{2,0}=t .
\end{equation}
The first correction is generically nonzero even with the spectral
label held fixed.

The asymptotically free solution has leading shift character
$T_i\chi=t^{i-N}s_i\chi$ and $E_r=e_r(s_1,\ldots,s_N)+O(p)$
\cite[Thm.~2.7]{QEllLNS}. To compare its $p=0$ expansion with
oval~5, denote its coordinates by $Y_i$ and put
$Y_i=X_{N+1-i}$, $s_i=b_{N+1-i}$. The small ratio
$Y_{i+1}/Y_i$ becomes $X_{N-i}/X_{N+1-i}$ and the same character
satisfies $T_{X_j}\chi=t^{1-j}b_j\chi$. This identifies both the
order of expansion and its leading term. Formula
\eqref{eq:quantum-ers-specialization} computes a scalar away from
poles of the specialization and zeros of the denominator.

There is a separate finite spectral problem on the trace-zero Cartan.
In Hasegawa's normalization, level $c=\ell\in\mathbb Z_{>0}$ gives
$t=Q^{-\ell/N}$ on chosen logarithmic lifts. The operators with
shifts projected to this Cartan preserve symmetric theta sections of
level $\ell$ \cite[\S6]{HasegawaRS}. The restricted matrices commute,
and on their simple locus diagonalization gives joint eigenvalues in a
finite space. For the elliptic quantum group realization on the
zero-weight space of the symmetric power of degree $N\ell$, Billey's
nested Bethe ansatz gives eigenvalues of the first Ruijsenaars operator
\cite{BilleyRS}. Neither specialization asserts completeness for
arbitrary Bloch data.

\subsubsection{Affine Laumon spaces and the quantum affine action}
\label{sec:ers-laumon-K}
Let $\mathcal L_{\mathbf d}$ be the moduli space of rank-$N$ framed
parabolic sheaves on $\mathbb P^1\times\mathbb P^1$ with a periodic
full flag along one coordinate line and degrees $\mathbf d$.
Write $T$ for the framing torus times the two surface rotations,
and $R(T)$ for its representation ring. The geometric representation
uses all degrees at once.

\begin{definition}\label{def:ers-laumon-module}
The localized affine Laumon module is
\[
 K_{\rm loc}=\bigoplus_{\mathbf d\ge0}
 K_T(\mathcal L_{\mathbf d})\otimes_{R(T)}\operatorname{Frac}R(T).
\]
A simple Hecke correspondence relates two flags that agree away from
one color, where the quotient is a length-one sheaf. Pullback,
tensoring with powers of its tautological line, and pushforward
along the second projection give operators between the degree summands.
\end{definition}

\begin{theorem}[Negu\c{t} {\cite[Theorem~1.1]{LaumonVerma}}]\label{thm:ers-laumon-verma}
Under the geometric action of $U_q(\widehat{\mathfrak{gl}}_N)$,
$K_{\rm loc}$ is the universal Verma module over the equivariant
coefficient field. The unit class in degree zero is its lowest weight
vector, and the multidegree records the weight relative to this vector.
\end{theorem}
For the lowest weight convention see \cite[(3.50)--(3.51)]{LaumonVerma}.

For $N\ge 3$ two related actions admit explicit fixed-point formulas.
In equivariant cohomology Feigin, Finkelberg, Negu\c{t} and Rybnikov
construct the affine Yangian action and compute its matrix coefficients
\cite[Theorems~3.19 and~3.20]{LaumonYangian}. In equivariant $K$-theory
Tsymbaliuk gives the quantum toroidal action and its matrix coefficients
in the affine Gelfand-Tsetlin basis
\cite[Theorem~4.13 and Proposition~4.15]{LaumonTsy}.
These cyclic presentations use two distinct neighbors of each color
\cite[Remark~3.16]{LaumonYangian}, \cite[Theorem~4.9 and \S4.10]{LaumonTsy}.
At $N=2$ we use Negu\c{t}'s Verma module identification directly.

Shen treats specialization of the equivariant parameters. Away from
critical level the corresponding specialized $K$-group gives the
contragredient dual Verma module, using a version of stable envelopes
to control the lattice before specialization \cite[\S4]{LaumonShen}.

\subsubsection{The affine Laumon wave and the Wilson-loop energies}
\label{sec:ers-wilson-statements}
There are two questions at finite rank. Does the affine Laumon series
give the stationary eRS wave? Which equivariant insertion computes the
eigenvalue of $\mathsf D_r(p)$? The first question concerns a surface
defect with position variables $X_i$. The second concerns a line
insertion in the bulk ADHM theory, with framing weights $a_i$.

\paragraph{The surface defect.}
For a multiplicative mass $\mu$, write
$\Lambda_{-\mu}V=\sum_j(-\mu)^j\wedge^jV$. The equivariant Euler
characteristic defined by localization is
\begin{equation}
 Z_K(\mathbf y;\mu)=\sum_{\mathbf d\ge0}\mathbf y^{\mathbf d}
    \chi_T\!\left(\mathcal L_{\mathbf d},
                 \Lambda_{-\mu}T^*\mathcal L_{\mathbf d}\right).
 \label{eq:ers-laumon-character}
\end{equation}
Shiraishi identifies the fixed-point expansion with his non-stationary
Ruijsenaars series
\cite[Theorem~3.3 and Proposition~3.4]{QEllShiraishi}.
Proposition~\ref{prop:laumon-genus-boundaries} realizes this character
at $\omega=0$ in the two-parameter elliptic genus.

\input{sections/wilson-shiraishi-conventions}

Langmann, Noumi and Shiraishi construct the normalized stationary
joint eigenfunction in the generic chamber and prove convergence
under their parameter hypotheses \cite[Theorems~2.6--2.7]{QEllLNS}.
Its identification with the normalized partition series is stated
as a conjecture in \cite[\S7]{QEllLNS}. For the related little-string
partition functions, Filoche, Hohenegger and Kimura compare the bulk
and constant-term normalizations. Their recursion for cancellation of
poles is checked in rank two for pairs of partitions of total size at
most twelve \cite[(2.84)]{WilsonFHK}. This bound concerns the
recursion for the normalization.

\paragraph{Which insertion enters the energy?}
Let $F$ be a bulk ADHM fixed point of instanton number $|F|$, with
localization weight $w_F$ excluding $p^{|F|}$. Denote the framing
character by $W=\sum_i a_i$ and the instanton character by $V_F$.
The universal sheaf has character at the origin
\[
 \mathcal E_F=W-(1-e^{-\epsilon_1})(1-e^{-\epsilon_2})V_F .
\]
For a virtual character, set
$\Lambda_z(\sum_\alpha n_\alpha e^\alpha)
 =\prod_\alpha(1+ze^\alpha)^{n_\alpha}$. Define the bulk insertion by
\[
 \mathcal W_r(a;p)=\lim_{\epsilon_2\to0}
 \frac{\sum_F p^{|F|}w_F\,[z^r]\Lambda_z(\mathcal E_F)}
      {\sum_F p^{|F|}w_F}
\]
whenever the coefficientwise limit exists. Division precedes the
limit because individual bulk weights have poles. At $p=0$ one has
$\mathcal W_r(a;0)=e_r(a)$.

In \cite[Conjecture~5.1]{QLowADHM} the proposed energy is described
using $\wedge^r W$ for the \emph{constant} framing bundle. Taken
literally, its normalized insertion is $e_r(a)$ at every $p$.
This cannot give even the first energy at generic coupling, as
\eqref{eq:ers-empty-partition-energy} shows. Replacing $W$ by
$\mathcal E_F$ gives the fundamental insertion used in joint work with
Bullimore and Kim \cite[(4.31)]{QEllBKK}. The
fundamental $SU(N)$ loop in that paper divides the $U(N)$ insertion by the Abelian
factor \cite[(4.33)--(4.35)]{QEllBKK}
\[
 \mathcal A_1=
 \frac{(p/t;p)_\infty(pt/Q;p)_\infty}
      {(p;p)_\infty(p/Q;p)_\infty}.
\]
The second loop in rank three is obtained by charge conjugation
\cite[(4.46)]{QEllBKK}. The summary in \cite[\S6.1.1]{QEllBKK}
refers to (4.31) for the skew powers. The computation in \S4.4 of
that paper specifies that higher insertions require a modification.

For the full line we use the normalized $qq$-character of Hatsuda,
Sciarappa and Zakany \cite[(B.25)--(B.30)]{WilsonHSZ}. Its contour
includes an auxiliary partition as well as the $N$ bulk partitions.
Divide by both partition functions in their (B.28), remove the common
tree monomial, and put $z=-X^{-1}$, where $X$ here is their line
variable. Write $\mathcal L_r(a;p)$ for the coefficient of $z^r$
in its stationary limit. Then $\mathcal L_r(a;0)=e_r(a)$.
The factor $(-1)^n$ in the first sum of their (B.30) reads
$(-1)^\ell$ for the term indexed by $\ell$, as in the second sum.
That equation proposes the exterior coefficients as the energies of
their primed Hamiltonians. The calculation below compares them with
\eqref{eq:quantum-ers-family} in the Macdonald normalization.

\paragraph{A corrected finite-rank form of Conjecture~5.1 of \cite{QLowADHM}.}
To specify the wave in terms of the affine Laumon spaces, use the series
of \cite[Definition~1.2 and Proposition~3.4]{QEllShiraishi} with the
interaction and framing fixed above. Write
\[
 f_\kappa(X;s,p)=
 f^{\widehat{\mathfrak{gl}}_N}
 (p^{\delta/N}X,p^{1/N}\mid s,\kappa\mid Q,Q/t).
\]
Here $\operatorname{CT}_X$ extracts the term independent of all
relative positions at each degree in $p$. The geometric proposal in
this normalization takes the following form.

For generic ordered $s_i=t^{N-i}Q^{\lambda_i}$ the coefficientwise
stationary limit exists by Theorem~\ref{thm:ers-laumon-stationary}.
In the homogeneous chamber Theorem~\ref{thm:ers-laumon-all-ranks}
identifies the joint eigenfunction
\[
 \Psi(X;s,p)=X^\lambda\lim_{\kappa\to1}
       \frac{f_\kappa(X;s,p)}{\operatorname{CT}_X f_\kappa(X;s,p)},
 \qquad
 \mathsf D_j(p)\Psi=E_j(s;p)\Psi,\qquad 1\le j\le N .
\]
The comparison of the energies with insertions of the full Wilson
line is a separate assertion.

\begin{theorem}\label{thm:ers-wilson-all-ranks}
Fix generic $Q,t$ and generic framing $a=s$ in the homogeneous
chamber. For $N\ge2$ the normalized stationary full Wilson polynomial
is the joint energy polynomial of elliptic Ruijsenaars,
\[
 \sum_{r=0}^N(-w)^r\mathcal L_r(s;p)
    =\sum_{r=0}^N(-w)^r E_r(s;p).
\]
The identity holds coefficientwise in $p$. In particular for framings
$s,s^\circ$ of equal determinant and invertible denominators,
\[
 \frac{E_r(s;p)}{E_r(s^\circ;p)}
   =\frac{\mathcal L_r(s;p)}{\mathcal L_r(s^\circ;p)},\qquad 1\le r<N .
\]
For $r=1$ the right side also equals
$\mathcal W_1(s;p)/\mathcal W_1(s^\circ;p)$.
\end{theorem}

Proposition~\ref{prop:wilson-stationary-moments} establishes the
stationary limits of the insertions. Theorem~\ref{thm:wilson-folded-two}
gives the direct two-particle proof. In rank three,
\eqref{eq:wilson-three-energies} recovers both energies from two
framing orbits. In arbitrary rank, restriction of the particle
operators to a geometric progression gives
\eqref{eq:wilson-particle-separated}, and interpolation on $N-1$
orbits identifies all the coefficients. At the first differing
positive order in $p$ the two candidates agree in the constant and
leading coefficients in $w$. Their difference at that order divided
by $w$ has degree at most $N-2$, so its values at $N-1$ distinct
nonzero nodes suffice (Lemma~\ref{lem:wilson-orbit-uniqueness}).

In the gauge-theory formulation one divides the full surface-defect
partition function by the uninserted bulk partition function at
finite second rotation, takes the stationary limit and restores the
Coulomb character. For the affine Laumon numerator specified above,
Theorem~\ref{thm:ers-laumon-stationary} shows that the two denominators
have a regular, invertible ratio at every degree. Thus they give the
same stationary eigenline in every rank.

The determinant gives $E_N=\prod_i s_i$. On the generic chamber
branch the normalized first eigenline is unique, and each commuting
$\mathsf D_r$ preserves it. Thus the first equation suffices for the
wave assertion once the stationary limit with the prescribed leading
term has been established. It does not determine the higher Wilson
coefficients. The comparison of energies can also be tested directly
using the stationary particle eigenvalues of \cite{QEllLNS}, without
any assumption on the surface-defect series.

\paragraph{Evidence and scope.}
At one instanton the residue calculation in Section~\ref{sec:ers-wilson-comparison} gives
$\mathcal L_r=E_r+O(p^2)$ for every $r$ and $N$ in the normalization
above. For $2\le r<N$ the difference from $\mathcal W_r$ depends on
the framing even after division by the tree character. In degree one,
\eqref{eq:wilson-fundamental-exact-factor} proves
$\mathcal L_1=\mathcal W_1/\mathcal A_1$ to all orders.
For $N=2$ the proof of the energy identity uses the polynomiality of
the full five-dimensional line \cite[\S5]{WilsonKim} and a
multiplicative application of the partition involution of Grekov and
Nekrasov \cite[Appendix~A]{GN}. The same orbit equations determine the joint energies for $N\ge3$
by Lemma~\ref{lem:wilson-orbit-uniqueness} and the particle
specialization in \eqref{eq:wilson-fused-tail}.
Equation~\eqref{eq:wilson-all-rank-curvature} proves the fundamental
comparison to second order in $\log(t/Q)$ at every instanton degree. The ancillary files give the framings and degrees for independent
higher-order comparisons.

In joint work with Bullimore and Kim, the author tested the surface-defect equations in
ranks two and three through total degree five in the respective
fractional-instanton variables \cite[\S4.5]{QEllBKK}. A term $p^j$
has balanced degree $(j,\ldots,j)$ and total degree $Nj$ in that
grading. For the particle energies, \cite[(3.62), (4.49), Tables~7,
8 and~12]{WilsonHSZ} give one-instanton fundamental formulas and
numerical comparisons at selected quantized states. The successive
truncations there are labeled up to $O(Q_{\rm 5d}^4)$. The large-rank comparison with quantum
multiplication on ADHM spaces in \cite[Conjecture~5.4]{QLowADHM}
is a separate question.

The geometric correspondences give other spectral equations.
Negu\c{t}'s Ext construction gives commutation relations in
$K$-theory and a differential Calogero-Moser eigenfunction theorem
in cohomology \cite[Theorem~1.5 and Propositions~2.55, 2.58, 2.61]{QEllNegut}.
As explained in the introduction of that work, obtaining a difference
equation from the trace requires identifying the $K$-theoretic Ext
operator with a quantum affine intertwiner. The cohomological theorem
does not supply the positive-mode identity below. For difference Toda equations and
wall crossing on chainsaw varieties see \cite{LaumonBF,LaumonWall}.
For the non-stationary series there are intertwiner and convergence
results at specific parameters \cite{LaumonDIM,LaumonNS} and a
level-two elliptic DAHA conjecture \cite[Conjecture~51]{LaumonAS}.
The affine Laumon difference equation with four fundamental flavors
in rank two \cite{QEllAH2}, its proposed higher-rank extension
\cite{QEllAH3}, and the affine relativistic Toda theorem
\cite{LaumonToda} concern different specializations.

\subsubsection{The eigenfunction equation for the affine Laumon series}
\label{sec:ers-laumon-wave-proof}
We first take the stationary limit directly in the fixed-point formula.
There are two useful expansions. Expanding in $p$ at fixed interaction
keeps every relative position degree. Expanding in $t-1$ at fixed
spectral weights keeps every elliptic degree. At $t=1$ the wave reduces
to its leading character. At $t=Q$ the product in
\eqref{eq:dell-equal-shift-laumon-product}, with the chamber order
reversed here, gives the free-shift eigenfunction after conjugation.
These specializations hold at generic framing before imposing a
partition weight. We now allow the coupling to vary.

\input{sections/laumon-cyclic-degrees}
\input{sections/laumon-one-turn-poles}
\input{sections/laumon-linearized-wave}
\input{sections/laumon-rank-two-first-winding}

\subsubsection{From three particles to arbitrary rank}
\label{sec:ers-higher-rank-framings}
\input{sections/laumon-rank-three-checks}
\input{sections/laumon-higher-rank-framings}
\input{sections/laumon-higher-rank-theta}
\input{sections/laumon-higher-rank-induction}

\input{sections/wilson-bulk-insertion}
\input{sections/wilson-first-energy}
\input{sections/wilson-first-comparison}

\input{sections/rep-daha-3}
\input{sections/rep-pairing}
\input{sections/rep-sheaves}
\input{sections/rep-meromorphic}
\input{sections/rep-finite-kernel}

\input{sections/rep-coproduct}

%% file: sections/ers-prym.tex
\subsubsection{Prym coordinates at the double-elliptic boundary}\label{sec:ers-prym}
Return to the centered pencil $A-\lambda B'$ of
Section~\ref{par:hom3} on the smooth split chart. Here
$A=\Xi(z)$, $B'=\Xi(z-N\eta)\operatorname{diag}(P_a)$,
$t=e^{2\pi i\eta}$ and $z$ is the base variable, with
$p=e^{2\pi i\tau}$. Throughout this comparison $\lambda$ is
the surface coordinate. Its reciprocal is the spectral eigenvalue
denoted by $\lambda$ in Definition~\ref{def:oval-three-ba-oper}.
Set $z_i=q_i$, $Y_i=P_i$ in the particle matrix above and put
$d_i=\prod_{b\ne i}\theta(q_i-q_b)$. Cramer's rule replaces
column $i$ of $\Xi$ by column $j$ evaluated at $q_j+\eta$,
with its multiplier $P_j$. The alternating theta determinant gives
\[
 (A^{-1}B')_{ij}
 =P_j\frac{\theta(z+q_i-q_j-\eta)}{\theta(z)}
       \frac{\prod_{b\ne i}\theta(q_j-q_b+\eta)}{d_i}
 =\frac{d_j}{d_i}L^R_{ij}(z).
\]
Consequently \eqref{par:BA} gives the quotient line $\mathcal M$
of Section~\ref{sec:ba-spectral-line} in the diagonal frame.
Write $\rho:\widetilde C\to E_\tau$ for the degree-$N$ normalized
cover, where $E_\tau=\mathcal E_\tau$, and
$F=\rho_*\mathcal M=\bigoplus_a B_{-q_a}$.

The generalized Jacobian of the nodal support is an extension of
$\operatorname{Jac}(\widetilde C)$ by one copy of
$\mathbb C^\times$. Restriction from $\operatorname{Pic}^0(X_0)$
acts by the whole gluing factor and by pullback of the elliptic
Jacobian. Thus \eqref{par:red} is a torsor for
$\operatorname{Jac}(\widetilde C)/\rho^*\operatorname{Pic}^0(E_\tau)$.
Fixing $\det\rho_*\mathcal M$ fixes the norm, since their ratio is
$\det\rho_*\mathcal O_{\widetilde C}$. The identity component of
the norm kernel, the Prym variety, maps isogenously to this quotient
because norm after pullback is multiplication by $N$.

\par\smallskip\noindent\textbf{Explicit differentials.}\enspace
Use the characteristic section of Section~\ref{sec:boundary-1-3},
writing its arguments to distinguish it from the bundle $F$,
\[
 F(z,\lambda)=\sum_{k=0}^N(-\lambda)^k H_k\theta(z-k\eta),
 \qquad H_0=H_N=1 .
\]
Vary $H_1,\ldots,H_{N-1}$ at fixed $\tau,\eta$. On
$\widetilde C$ put
\[
 \mu_k=\partial_{H_k}\log\lambda\,dz
       =-\frac{(-\lambda)^k\theta(z-k\eta)}{\lambda F_\lambda}\,dz,
                  \qquad 1\le k<N.
\]
At a ramification point use $dz/F_\lambda=-d\lambda/F_z$.
At $P_+=(0,0)$ use $\lambda$ as a parameter. At
$P_-=(N\eta,\infty)$ write the equation as
$w^NF(z,1/w)=0$ with $w=1/\lambda$. The respective exponents
$k-1$ and $N-k-1$ are nonnegative, so the differentials are
holomorphic. Their trace vanishes since the product of the $N$
values of $\lambda$ over $z$ is $\theta(z)/\theta(z-N\eta)$,
independent of the varying coefficients. A linear relation would
give a polynomial of degree less than $N$ vanishing on all sheets
at a general $z$. Thus the $\mu_k$ form a basis of the
$(N-1)$-dimensional space of trace-zero differentials.

Write $B=\{(z_b,\lambda_b)\}_{b=1}^{N-1}$ for the retained divisor,
with distinct points away from the branch points and the endpoints.
On the interpolation chart of Section~\ref{sec:dell-quot} choose
fixed initial base coordinates $z_b^0$, local sheets, paths and
logarithms. Differentiate the integrals at fixed upper base
coordinates to obtain the angles $\varphi_k$. The total differential is
\[
 \varphi_k=\sum_b\int_{z_b^0}^{z_b}\mu_k,\qquad
 d\!\left(\sum_b\int_{z_b^0}^{z_b}\log\lambda\,dz\right)
 =\sum_b\log\lambda_b\,dz_b+\sum_k\varphi_k\,dH_k .
\]
Taking the exterior derivative and using \eqref{par:sep} gives
\[
          \Omega=\sum_{k=1}^{N-1}dH_k\wedge d\varphi_k .
\]
For $N=2$, $\mu_1=\theta(z-\eta)\,dz/
 (2\lambda\theta(z-2\eta)-H_1\theta(z-\eta))$.

\par\smallskip\noindent\textbf{The two flags.}\enspace
The finite cyclic cover of the limiting ruling retains the action $(z,\lambda)\mapsto(z-\tau,t\lambda)$. The Baker-Akhiezer flag at oval~3 is recovered by spectral reconstruction. With the fixed auxiliary line $\mathcal M_0$ of degree $N-1$, solve
\[
          \mathcal O_{\widetilde C}(D_{\rm BA})=\mathcal M_0(NP_+)\otimes\mathcal M^{-1}.
\]
The line has degree $N$ on a genus-$N$ curve. Off the special locus
it has one section up to scale. On the regular marking locus of
Section~\ref{sec:ba-regular-marking}, order its zeros and evaluate
the normalized Baker-Akhiezer section there. Each shift
$x\mapsto x-\eta$ multiplies the component at $P$ by
$\lambda(P)^{-1}$ in the surface convention. The resulting flag
depends on this ordering of $D_{\rm BA}$, a divisor of degree $N$.
The retained divisor $B$ has degree $N-1$. A finite-order deck
action cannot specialize as an action to a non-torsion translation.
The spectral line and Abel inversion supply the passage between
the flags.

\subsubsection{Recovering the distinguished particle at oval 3}
Let $\widetilde Q=\ell^\vee|_{\widetilde C}
=\omega_{\widetilde C}\otimes\mathcal M^{-1}$ as in \eqref{par:BA}.
Finite duality gives $\rho_*\widetilde Q=F^\vee$. The determinant of
this bundle is trivial by centering. Computing the same determinant
from $\widetilde Q=\mathcal O_{\widetilde C}(B)\otimes\rho^*B_{q_1}$
determines the multiple $Nq_1$ of the distinguished position,
\[
              \sum_{b\in B}z_b=
                       \binom N2\eta-Nq_1\quad\text{in }E_\tau .
\]
To see the constant, $\widetilde C$ has divisor line
$\mathcal O_Y(NE_\infty)\otimes\rho^*\mathcal O_{E_\tau}([0])$. Push down the structure sequence of $\widetilde C$. Relative duality and
$\mathcal O_Y(E_0-E_\infty)=\rho^* B_{-\eta}$ give
\[
 (R^1\rho_*\mathcal O_Y(-\widetilde C))^\vee
 =\bigoplus_{j=1}^{N-1}\mathcal O_{E_\tau}([0])\otimes B_{j\eta}.
\]
Taking determinants gives
$\det\rho_*\mathcal O_{\widetilde C}=\mathcal O_{E_\tau}(-(N-1)[0])\otimes B_{-\binom N2\eta}$.
The effective divisor $B$ adds $\sum[z_b]$ and the twist adds $B_{Nq_1}$, giving the identity.

\par\smallskip\noindent\textbf{Counting the lifts.}\enspace
For $B$ in the regular image, interpolation fixes $C$. Each of the
$N^2$ choices for $q_1$ fixes the line \eqref{par:BA}, hence the
unordered split data by the inverse construction of
Section~\ref{par:hom3}. The projection onto the distinguished
summand is unique up to scalar since the flat factors are distinct.
Every choice occurs. For $\epsilon\in E_\tau[N]$ replace
$\mathcal M$ by $\mathcal M\otimes\rho^*B_{-\epsilon}$. This sends
every $q_a$ to $q_a+\epsilon$. The determinant of the pushforward,
the support and all projection zeros are unchanged, and the open
residue condition is preserved. The two generators act by
\[
      (q_a,P_a)\mapsto(q_a+1/N,P_a),\qquad
      (q_a,P_a)\mapsto(q_a+\tau/N,tP_a)
\]
simultaneously for all $a$, with the periods in Section~\ref{par:family} used to recenter lifts. The second formula follows by the cyclic row change under $z\mapsto z-\tau$ in $\Xi$. The shifted argument $z-N\eta$ contributes $t^{-1}$, canceled by the momentum factor.

The second generator leaves the fixed torus chart when $p\to0$. This explains the different counts $N^2$ and $N$ on the two open charts. For two particles they are four and two. No degree jump in a proper finite flat map is being asserted.

\subsubsection{The second Abel coordinate}
At oval~3 choose lifts of the retained points with
$\sum_b z_b=\binom N2\eta-Nq_1$ exactly. This removes the ambiguity of the product of fiber coordinates. Indeed lattice changes with zero total $\tau$-shift preserve that product. In these lifts
\begin{equation}\label{par:product3}
                         \prod_b\lambda_b=P_1 .
\end{equation}
For a direct proof, translate all the retained $q_a$ by $s$ and $q_1$ by $-(N-1)s$. Each retained equation translates $z_b$ by $Ns$ with $\lambda_b$ fixed. Contracting \eqref{par:sep} with this translation yields
\[
       -N\sum_b d\log\lambda_b
          =\sum_{a>1}d\log P_a-(N-1)d\log P_1
          =-N\,d\log P_1.
\]
Thus the ratio in \eqref{par:product3} is independent of the
particle data at fixed coupling. The regular locus in the centered
particle parameter space is connected, and the product is symmetric
in the retained points. Inversion $(q_a,P_a)\mapsto(-q_a,P_a^{-1})$
sends $(z,\lambda)$ to $(N\eta-z,\lambda^{-1})$. Indeed theta
inversion permutes the rows of $\Xi$ up to constants and interchanges
the two pencil terms up to nonzero column factors. This preserves the
sum convention for the new positions and inverts the ratio. Hence
the ratio is a sign. By Proposition~\ref{prop:apexnew-ersinc} the
retained points tend to $(q_a-q_1,P_a^{-1})$, $a>1$, at small
coupling. These lifts satisfy the limiting sum convention, and
$\prod_{a>1}P_a^{-1}=P_1$. The sign is therefore positive, and
analytic continuation proves \eqref{par:product3} on the generic
family.

%% file: sections/wilson-shiraishi-conventions.tex
Put $Q=q_{\rm s}$ and $\delta_i=N-i$. We use Shiraishi's order of the
coordinates, with small ratios $X_{i+1}/X_i$. In his notation the
stationary candidate for the first Hamiltonian is
\[
 X^\lambda
 f^{\mathrm{st}.\widehat{\mathfrak{gl}}_N}
       (p^{\delta/N}X,p^{1/N}\mid s\mid Q,Q/t),
 \qquad s_i=t^{N-i}Q^{\lambda_i},\qquad
 (p^{\delta/N}X)_i=p^{(N-i)/N}X_i .
\]
Here $f^{\mathrm{st}.\widehat{\mathfrak{gl}}_N}$ is defined by
dividing the non-stationary series by its constant term in the
position ratios and then taking $\kappa\to1$
\cite[Definitions~1.11, 1.13 and Conjectures~1.12, 1.14]{QEllShiraishi}.
In the torus convention of his Theorem~3.3 the framing weights are
$t_i^2=\kappa^{N-i}s_i$ and the second rotation is $q'=\kappa^N$.
Conjecture~1.12 concerns the normalization and the stationary limit.
Theorem~\ref{thm:ers-laumon-stationary} proves the coefficientwise
pole order and regularity of the normalized formal series.
Conjecture~1.14 is the eigenvalue equation for the first operator.
Its eigenvalue is a scalar series beginning with $\sum_i s_i$.
Shiraishi makes no identification of its coefficients with Wilson loops.

There are two appearances of the interaction in these formulas.
In Proposition~3.4 of \cite{QEllShiraishi} the Euler characteristic
of $\Lambda_{-\mu}T^*\mathcal L_{\mathbf d}$ occurs in the series whose
last argument is $1/\mu$. Thus $\mu=t/Q$ in the displayed stationary
candidate. The momentum elliptic parameter has been set to zero.
The position elliptic parameter $p$ is formal. We write $\mu=t/Q$
for the scalar denoted by $s$ in the Pieri rule of Section~2
and reserve $s=(s_1,\ldots,s_N)$ here for the spectral weights.
The interpolation below uses $\beta=\mu^{-1}=Q/t=Q^{-r}$, that is,
$t=Q^{r+1}$. The specialization $t=Q^{-r}$ concerns a different
support calculation. In principal grading the degree variables are
$\mathfrak p\mu X_{i+1}/X_i$, cyclically. Substituting
$\mathfrak p=p^{1/N}$ and $p^{\delta/N}X$ gives
\[
 \mu X_2/X_1,\ldots,\mu X_N/X_{N-1},\quad
 \mu p X_1/X_N .
\]
The product is $\mu^Np$. Keeping $\mu^{\sum_i d_i}$ with the Euler
characteristic leaves $p$ for a complete turn of the sector fugacities.
Bulk division in the gauge-theory series and constant-term division
in Shiraishi's series can alter a wave by a position-independent factor
without affecting its energy. Identifying the two series before
normalization is a separate assertion.

A rank-two coefficient fixes the gauge-theory convention without a
choice of square root for a theta function. At $p=0$, put $y=X_2/X_1$.
For the chamber wave $X^\lambda(1+by+O(y^2))$ the first operator has
coefficients $(t-y)/(1-y)$ and $(1-ty)/(1-y)$. Comparing the
coefficient of $y$ gives
\[
 b=\frac{Q(t-1)(s_1/t-s_2)}{(Q-1)(s_1-Qs_2)} .
\]
In \cite[(4.39)]{QEllBKK} the $z=\tau_2/\tau_1$ coefficient of
$\mathcal D^{(+)}$ is precisely this expression with
$Q=q$, $t=\eta^2$, and $(s_1,s_2)=(\mu_1,\mu_2)$ in the notation
of that paper. The negative chamber interchanges the two framings.
In particular their adjoint mass is $e^m=q/\eta^2=Q/t$ by
\cite[(4.12)--(4.14)]{QEllBKK}. The theta and plane-wave prefactors of
\cite[(4.40)--(4.42)]{QEllBKK} must be retained when converting the
operator acting on a series with constant term one to one acting on
the full wave $X^\lambda f$. At fixed central character a common
rescaling of the spectral weights cancels in ratios of degree-$r$
energies. In the opposite KS chamber at equal coupling,
Proposition~\ref{prop:dell-equal-shift-laumon} instead gives shift
characters $Q^{\ell_i+i-1}$ proportional to the inverses of the KS
framing weights. One must fix which framing enters the universal
sheaf before comparing exterior powers.

%% file: sections/laumon-cyclic-degrees.tex
\paragraph{The wave equation on the boundary of the cyclic chamber.}
Put $y_i=X_{i+1}/X_i$ for $i<N$ and $y_N=pX_1/X_N$.
Write $y^d=\prod_i y_i^{d_i}$, so $p=\prod_i y_i$.
Remove the leading character from the eRS chamber wave and choose its
position-independent term to be one as a series in $p$. For generic
$Q,t,s$, the stationary limit of Shiraishi's normalized Laumon series
exists and agrees with this wave in every coefficient $[y^d]$ with
$\min_i d_i=0$. The other exponents can be arbitrarily large. The
joint equations also hold at $d=(1,\ldots,1)$ with the first energy
corrections in \eqref{eq:wilson-first-pieri}.

To see this, first set $y_N=0$. Proposition~4.8 of
\cite{QEllShiraishi} identifies the restricted partition sum, before
taking $\kappa\to1$, with the finite Macdonald series at spectral
weights $\kappa^{-\delta}s$ and interaction $t$. Indeed the last
argument of the affine series is $Q/t$, and the spectral argument in
that proposition is $\kappa^\delta$ times that of the finite series.
The constant-term divisor of the affine series restricts to one on this
face. The finite Macdonald coefficients are regular at $\kappa=1$
for generic $s$, and Proposition~4.3 of the same paper gives the
trigonometric first eigenvalue $\sum_i s_i$. The eRS wave restricted
to $y_N=0$ solves that same equation. Both series have leading term
one and the nonresonant trigonometric recurrence determines each
coefficient uniquely.

This argument applies on every face. For $i\ne j$ denote the cyclic
product $y_i\cdots y_{j-1}$ by $b_{ij}$, so $b_{ij}b_{ji}=p$.
Conjugating \eqref{eq:quantum-ers-family} by the leading character
gives the following action on a chamber monomial:
\[
 y^d\sum_{|I|=r}\prod_{i\in I}\bigl(s_i Q^{d_{i-1}-d_i}\bigr)
 \prod_{i\in I,\,j\notin I}
      \frac{\Theta_p(b_{ij}/t)}{\Theta_p(b_{ij})},
 \qquad d_0=d_N .
\]
For $i<j$ the change to $b_{ij}$ contributes a factor $t$, and for
$i>j$ one uses $\Theta_p(p/v)=\Theta_p(v)$. The total power of $t$
cancels against the character and $t^{\binom r2}$ in the operator.
The formula is invariant under simultaneous cyclic permutation of the
$y_i$ and $s_i$, as is Shiraishi's fixed-point sum
\cite[Definition~1.2]{QEllShiraishi}. Uniqueness and the chosen
normalization give the same covariance for the eRS wave. Rotating
$y_N=0$ now proves the coefficient identity on every $y_j=0$.

Finally, $[y_1\cdots y_N]$ of the normalized Laumon wave is zero
already at finite $\kappa$ by constant-term division. The eRS wave
has the same coefficient by normalization. In the equation at this
degree all proper monomial divisors lie on the faces just treated.
Consequently it gives $[p]E_r$ from these boundary coefficients,
with the value calculated in \eqref{eq:wilson-first-pieri}. The
same argument covers every $d_i\in\{0,1\}$. The first equations
which depend on a new elliptic wave coefficient are those for
$p y_j$.

%% file: sections/laumon-one-turn-poles.tex
\paragraph{Regularity through one winding in every rank.}
At generic $Q,t,s$, the constant-term-normalized Laumon coefficient
$[y^d]$ is regular at $\kappa=1$ whenever $\min_i d_i\leq 1$.
In particular, on the entire first winding layer one can form the
stationary wave before asking whether it satisfies the spectral
equation.

Here is the pole calculation. Write $F_d(\kappa)$ for the coefficient
of the affine series before constant-term division, and put
$\mathbf 1=(1,\ldots,1)$. If $\min_i d_i=1$, the normalized
coefficient is exactly
\[
 F_d(\kappa)-F_{\mathbf 1}(\kappa)F_{d-\mathbf 1}(\kappa).
\]
Consider a tuple of partitions in the fixed-point sum. At generic
framing, only a self-pair in the denominator of
\cite[Definition~1.1]{QEllShiraishi} can give a pole at $\kappa=1$.
The first product in that definition has strictly negative $Q$-exponent
for a self-pair. In the second product the exponent can be zero only
at the first factor of a shifted factorial, with
$\lambda_\alpha=\lambda_\beta>\lambda_{\beta+1}$ and
$\beta-\alpha+1$ divisible by $N$. Thus a block of $h$ equal
positive rows gives $\lfloor h/N\rfloor$ vanishing denominator
factors. A block of $N$ equal rows of width $w$ contributes at least
$w$ to each $d_i$. On the first winding layer the only possible pole
is therefore simple. It occurs when one partition ends in at least
$N$ unit rows, and the vanishing factor is $1-\kappa^{-N}$. Deleting
$N$ terminal unit rows gives a tuple of degree $d-\mathbf 1$. Conversely,
appending $N$ such rows in any one framing color to any tuple of that
degree gives exactly one of the singular summands.

It remains to compare the residues in this bijection. The following
short tangent-character calculation keeps track of the nonvanishing
factors. In the notation $d_{i,l}=\lambda^{(l)}_{i-l+1}$ of
\cite[Proposition~3.2]{QEllShiraishi}, put
\[
 A_i=\sum_{l\le i}s_l(1-Q^{-d_{i,l}}),\qquad
 B_i=\sum_{l\le i}s_l^{-1}(1-Q^{d_{i,l}}).
\]
Indices on framings and partitions are periodic and only finitely many
summands are nonzero. At $\kappa=1$ the tangent character in that
proposition is
\[
 \frac{Q}{1-Q}\sum_{i=1}^N
  \left(A_i(B_{i-1}-B_i)+s_i B_{i-1}-s_i^{-1}A_i\right).
\]
Appending the rows in color $a$ adds $s_a(1-Q^{-1})$ to every $A_i$
and $s_a^{-1}(1-Q)$ to every $B_i$. The cross terms cancel by cyclic
summation. Thus the change in character is independent of the
original tuple and equals the character of a single column of height
$N$ in color $a$,
\[
 \sum_{i=1}^N \bigl(Qs_i/s_a+s_a/s_i\bigr).
\]
After removing its unique unit weight, the specialized multiset of
weights therefore factors into those of the original tuple and those
of this column with its unit weight omitted. The omitted denominator
in both singular summands is $1-\kappa^{-N}$, and the sector
monomial contributes the same factor $(t/Q)^N$ for the appended
rows. Consequently the residue of each enlarged tuple is its original
weight at $\kappa=1$ times the residue of the isolated column.
Summing over the original tuples and the choice of color gives
\[
 \operatorname*{Res}_{\kappa=1}F_d
  =F_{d-\mathbf 1}(1)\operatorname*{Res}_{\kappa=1}F_{\mathbf 1}.
\]
This cancels the pole in the normalized coefficient. The argument
also yields a finite formula for its value by subtracting the two
summands before taking the limit. Equality of this finite part with
the coefficient dictated by the particle equation is a further
condition when $d-\mathbf 1$ is nonzero.

This also compares the two normalizations through one instanton
in every rank. Give the uninserted bulk ADHM sum rotations
$Q,\kappa^N$, adjoint mass $Q/t$ and regular framings with
$a_i(1)=s_i$. At the one-box point of color $a$ the tangent weights
are $Q,\kappa^N$ and
$a_a/a_i,Q\kappa^N a_i/a_a$ for $i\ne a$
\cite[(4.9)--(4.14)]{QEllBKK}. At $\kappa=1$ these are precisely
the weights of the isolated Laumon column above. In both sums the
weight is the product of
$(1-(Q/t)y^{-1})/(1-y^{-1})$ over the tangent weights $y$,
times $(t/Q)^N$. In both sums the exceptional denominator is
$1-\kappa^{-N}$. Thus the residue of the bulk one-box sum equals
that of $F_{\mathbf 1}$. Their finite parts may differ. The ratio
of the position-constant term to the bulk sum has a regular limit
through degree one in $p$, with leading term one. For the same
affine Laumon numerator the two normalizations therefore give
the same eigenfunction equation through this degree.

%% file: sections/laumon-linearized-wave.tex
\paragraph{The affine Laumon eigenfunction to first order at $t=1$.}
\begin{proposition}\label{prop:ers-laumon-linearized}
Work modulo $(t-1)^2$
at finite $\kappa$, keep the spectral weights $s_i$ fixed, and divide
by the constant term in the position ratios as in
\cite[Definition~1.13]{QEllShiraishi}. Then the coefficientwise limit
$\kappa\to1$ exists. After restoring the character with shift weights
$t^{i-N}s_i$, the resulting wave solves all the equations
\eqref{eq:quantum-ers-family} modulo $(t-1)^2$, with
$E_r=e_r(s)$ in this quotient. We assume generic $Q,s$ throughout.
\end{proposition}
The assertion does not require a stationary limit at generic $t$.

To write the wave, use $y_i=X_{i+1}/X_i$ for $i<N$,
$y_N=pX_1/X_N$, and extend the indices of $y_i$ and $s_i$ cyclically.
With the leading character removed, the answer in this quotient is
\[
 1+(t-1)\!
 \sum_{a=1}^{N}\ \sum_{\substack{L\ge1\\N\nmid L}}
 \ \sum_{M\ge1}
 \frac{s_{a+L}-s_a}
 {(Q^M-1)(s_{a+L}-Q^{-M}s_a)}
 \left(\prod_{j=0}^{L-1} y_{a+j}\right)^M .
\]
This is a formal series in $y_1,\ldots,y_N$, whose product is $p$.
In particular, the assertion includes arbitrarily many turns around
the cycle.

\begin{proof}
In the homogeneous form of Shiraishi's fixed-point formula the last
interaction argument is $Q/t$, and the factor per box outside the
Nekrasov products is $t/Q$ times its cyclic variable
\cite[Definitions~1.1--1.2, Conjecture~1.14]{QEllShiraishi}.
For a positive difference $M$ between two successive row lengths of
one partition, its self factor at equal row indices contains
\[
 \prod_{j=0}^{M-1}\frac{1-Q^{1-M+j}/t}{1-Q^{-M+j}} .
\]
Thus every positive drop in every nonempty partition gives a zero at
$t=1$. The denominators are independent of $t$ and are regular at
generic finite $\kappa$. Modulo $(t-1)^2$ the only surviving
nonempty tuples consist of one rectangular partition of height $L$
and width $M$ at a single color $a$. Its degree monomial is
$(y_a\cdots y_{a+L-1})^M$.

Here is its coefficient. For a block with initial character $C$, the
ratio of the two length-$M$ Pochhammer products at $t=1$ telescopes
to $R(C)=(1-Q^M C)/(1-C)$. The two lists of initial characters in
Definition~1.1 for the rectangle are
\[
 \begin{aligned}
 A_d&=\frac{s_{a+d}}{s_a}\kappa^d
        Q^{-M\delta_{d\bmod N,0}},&&0\le d<L,\\
 B_d&=\frac{s_a}{s_{a+d}}\kappa^{-d}
        Q^{-M(1-\delta_{d\bmod N,0})},&&1\le d\le L .
 \end{aligned}
\]
Indeed only the last row of the rectangle gives a positive drop.
In the first product its distance to the other row is $d$.
In the second product the congruence uses that distance plus one.
The other partition has row length $M$ precisely when its color is
again $a$. These are the two powers of $Q$ in the display.
The $d=0$ block in the first list contributes
$(t-1)/(1-Q^{-M})$ modulo $(t-1)^2$, as follows from the self factor
above. For $1\le d<L$ one has $A_d B_d=Q^{-M}$ and
$R(A_d)R(B_d)=Q^M$. Including $(t/Q)^{ML}$, the coefficient of the
rectangular monomial is therefore
\[
 (t-1)\frac{R(B_L)}{Q^M-1}.
\]
When $N\mid L$ the monomial is $p^{ML/N}$. The position-constant
term removes exactly these rectangles to the order under
consideration, before any specialization of $\kappa$. When
$N\nmid L$ the colors $a$ and $b=a+L\pmod N$ are distinct.
Here $B_L\to Q^{-M}s_a/s_b$ is regular in $R$, giving exactly the
coefficient displayed for the wave. The cyclic exponent vector
determines the unbalanced rectangle uniquely. Its jump is $M$, its
higher entries form the interval starting at $a$, and its minimum
counts the complete turns times $M$.

It remains to apply the particle operators. After conjugation by
the leading character the constant chamber term in the summand for
$I$ is $\prod_{i\in I}s_i$. The powers of $t$ from the shift
characters, the reversed theta arguments, and $t^{\binom r2}$
cancel. At $t=1$ these summands are free shifts. For the monomial
of a rectangle from $a$ to $b$ the relative shift characters are
$Q^{-M}$ at $a$, $Q^M$ at $b$, and one elsewhere. The free
eigenvalue on this monomial minus $e_r(s)$ is
\[
 (Q^M-1)(s_b-Q^{-M}s_a)\,
 e_{r-1}\bigl((s_j)_{j\ne a,b}\bigr).
\]
The coefficient of the same monomial in the first variation of the
conjugated operator acting on $1$ is
$(s_a-s_b)e_{r-1}((s_j)_{j\ne a,b})$.
Indeed the theta product contributes, for the positive cyclic interval
$Y=y_a\cdots y_{a+L-1}$, the factor $(1-t^{-1}Y)/(1-Y)$ when
$a\in I$, $b\notin I$, and $(1-tY)/(1-Y)$ when
$b\in I$, $a\notin I$. Their first variations are
$\sum_{M\ge1}Y^M$ and $-\sum_{M\ge1}Y^M$, respectively.
All positive intervals with distinct endpoints occur as the theta
product runs through its elliptic translates. Multiplying the free
eigenvalue difference by the coefficient of the rectangle cancels
this first variation. No balanced term occurs. This proves the
joint eigenfunction assertion, including the central equation.
\end{proof}

\paragraph{Replacing the constant term by the uninserted bulk sum.}
To the same order in $t-1$, the preceding affine Laumon numerator can
also be divided by the ordinary ADHM partition function before the
stationary limit. Use the reciprocal rotations $q_1=Q^{-1}$,
$q_2=\kappa^{-N}$ and the mass $u=t/Q$ of the line integral.
For a tangent weight $y$ the normalized bulk weight factor is
$(y-u)/(\sqrt{u}(y-1))$. This inverts both the tangent weights and
the mass $Q_m=Q/t$ of Section~\ref{sec:ers-wilson-bulk-insertion}.
The sign per weight cancels in the even bulk tangent dimension.
The ratio of Shiraishi's constant term
to this bulk sum has a regular coefficientwise limit modulo $(t-1)^2$.
Its constant coefficient at $p=0$ is one. Since this ratio depends
only on $p$ and equivariant parameters, the eigenvalue equations
survive the change of normalization.

Indeed, at $u=q_1$ each removable corner of a bulk diagram gives
a zero, so here again one need only consider one rectangle of width
$M$ and height $k$ at one color. Its bulk degree is $kM$. Put
$\delta=q_2-1$. For a box of arm $A$ and leg $B$ in this rectangle
the same-color tangent weights are
\[
 q_1^{A+1}q_2^{-B},\qquad q_1^{-A}q_2^{B+1}.
\]
These are the arm and leg factors of the ordinary ADHM tangent
character in the reciprocal rotations. A mixed-color pair has weights
$y,q_1q_2/y$, where $y$ is regular and $y(1)\ne1,q_1$ at a generic
framing. At $u=q_1$ its two normalized factors have product tending
to one as $q_2\to1$. The same holds for a same-color box with $A>0$.
For $A=0$ and $B>0$ the corresponding product tends to $B/(B+1)$.
At $A=B=0$ the weights are $q_1,q_2$. The coefficient of $t-1$ in
their product is $1/\delta+O(1)$, while their constant term vanishes
at finite $q_2$. The entries with $A=0$ have legs $0,1,\ldots,k-1$.
Consequently the linear coefficient of the bulk weight of this
rectangle is $1/(k\delta)+O(1)$. The balanced rectangle of the
affine Laumon sum at the same color has width $M$ and height $Nk$.
Its coefficient of $(t-1)p^{kM}$ is
\[
 \frac{R(q_2^k)}{Q^M-1}=\frac1{k\delta}+O(1).
\]
Thus the poles cancel rectangle by rectangle in the ratio of the
two normalizations. The comparison uses the affine Laumon numerator
in both quotients. It does not require a termwise equality between
the two denominators.

%% file: sections/laumon-rank-two-first-winding.tex
\paragraph{The stationary two-particle Laumon eigenfunction.}
\begin{theorem}\label{thm:ers-laumon-rank-two}
Let $N=2$, $y=X_2/X_1$, $a=s_1/s_2$, and let $Q,t,a$ be generic.
Divide Shiraishi's affine Laumon series by its position-constant
term before taking $\kappa\to1$, and restore the character $X^\lambda$
as in Section~\ref{sec:ers-laumon-wave-proof}. The resulting wave
$X^\lambda f(y,p)$ is a joint eigenfunction of the stationary eRS
Hamiltonians to all orders in the formal chamber with cyclic variables
$y$ and $p/y$. Every coefficient is included, also at the boundary.
With the same affine numerator and the uninserted ADHM denominator
specified below the wave spans the same eigenline. The energies are
\[
 E_1=s_1+s_2+
 p\,s_2\frac{a(a+1)(Q-t)^2(t-1)^2}{t^2(a-Q)(aQ-1)}
 +s_2\sum_{k\ge2}p^k\epsilon_k,\qquad E_2=s_1s_2 ,
\]
where the position-constant equation determines each $\epsilon_k$.
The identities specialize to $t=Q^{r+1}$ for every $r\ge1$
at generic $Q,a$.
\end{theorem}

Theorem~\ref{thm:ers-laumon-all-ranks} extends this result to every
rank, using the two-particle theorem as its base case. Both proofs
begin with the following regularity statement. It also supplies the
undeformed quotient for the double-elliptic calculation in Section~1.

\input{sections/laumon-stationary-regularity}

\begin{proof}[Proof of Theorem~\ref{thm:ers-laumon-rank-two}]
Theorem~\ref{thm:ers-laumon-stationary} gives the normalized wave
and identifies the eigenline under a change of denominator.
Proposition~\ref{prop:ers-laumon-framing-induction} below proves that
the wave satisfies the first particle equation in every winding by the
Ext trace, the framing exchange \eqref{eq:ers-laumon-pure-framing}
and continuation to the boundary. Its interpolation starts with the
one-row formula below. The second Hamiltonian is the total shift
with its scalar prefactor, so its eigenvalue is $s_1s_2$.
We compute the first energy coefficient explicitly.
The cyclic variables are $y$ and $p/y$. Write
\[
 f(y,p)=\sum_{m\ge0}c_m y^m+p\sum_{m\ge-1}b_m y^m+O(p^2),
 \qquad c_0=1,\quad b_0=0 .
\]
Use the factor $h(v)=(1-\beta v)/(1-v)$ with $\beta=Q/t$, and put
$d(v)=vh'(v)/h(v)$. At charge $(m,0)$ the only pair of partitions
is $((m),\varnothing)$. Its weight is
\[
 c_m(\kappa)=\beta^{-m}\prod_{j=1}^m h(Q^{-j})h(aQ^{-j}/\kappa).
\]
In particular $c_m=c_m(1)$ and
$c_m/c_{m-1}=R(Q^m)$ with $R(x)=h(1/x)h(a/x)/\beta$.
At charge $(0,1)$ the single box of the other color gives
$b_{-1}=h(1/Q)h(1/(aQ))/\beta$.

Put
$A_j(x)=a t^j/x+t^{-j}x-a-1$. After removing $s_2 X^\lambda$
and multiplying by $\Theta_p(y)$, the equation is
\[
 a\Theta_p(y/t) f(y/Q,p)+\Theta_p(ty) f(Qy,p)
   =(E_1/s_2)\Theta_p(y) f(y,p).
\]
Use $(p;p)_\infty\Theta_p(y)=1-y+p(y^2-y^{-1})+O(p^3)$.
The order-zero equation is $A_0(x)R(x)=A_{-1}(x/Q)$.
At order one let $e=[p]E_1/s_2$. At $y^{-1}$ the equation is
$A_0(1/Q)b_{-1}=A_1(1)$, and the coefficient of $y^0$ gives
\[
 e=-A_{-1}(1/Q)b_{-1}-A_1(Q)R(Q)
 =\frac{a(a+1)(Q-t)^2(t-1)^2}{t^2(a-Q)(aQ-1)}.
\]
\end{proof}

For the recurrence in arbitrary winding, put
$f_{k,m}=[p^k y^m]f$, $\epsilon_k=[p^k]E_1/s_2$, and
$h_j=j(j-1)/2$. Coefficients with negative $p$-degree are zero.
The Jacobi triple product in the theta-cleared equation gives, in every degree,
\begin{equation}\label{eq:ers-laumon-theta-recursion}
 \sum_{j:\,h_j\le k}(-1)^j\!
 \left[
 \big(a t^{-j}Q^{j-m}+t^j Q^{m-j}\big) f_{k-h_j,m-j}
 -\sum_{\ell=0}^{k-h_j}\epsilon_\ell f_{k-h_j-\ell,m-j}
 \right]=0 .
\end{equation}
Only $j=0,1,-1,2$ occur for $k=1,2$. The normalized constant terms
are $f_{0,0}=1$ and $f_{k,0}=0$ for $k>0$.

\input{sections/laumon-rank-two-third-winding}

\paragraph{Independent checks in the first two windings.}
We now verify the first terms directly from the fixed points.
These calculations do not enter the induction.
For $m\ge1$, the term $p y^m$ has charge $(m+1,1)$. Counting the
boxes of the second color leaves four pairs of partitions. Their
weights, divided by $c_m(\kappa)h(1/Q)/\beta^2$, are as follows,
where $x=Q^m$. Each row follows by canceling the common factors of
the length-$m$ row in Shiraishi's Definitions~1.1--1.2
\cite{QEllShiraishi}.
\[
\renewcommand{\arraystretch}{1.4}
\begin{array}{c|l}
 ((m+1),(1)) &
 h(a/\kappa)h(1/(Qx))h(x/(a\kappa)) \\
 ((m),(1,1)) &
 h(\kappa^{-2})h(a/\kappa)h(1/(aQ\kappa))
 \,h(a\kappa/x)/h(a/(x\kappa)) \\
 ((m+1,1),\varnothing) &
 h(a/(Qx\kappa))h(x/\kappa^2)h(\kappa/a) \\
 ((m,1,1),\varnothing) &
 h(\kappa^{-2})h(a/(Q\kappa^3))h(\kappa/a)
 \,h(\kappa^2/x)/h(1/x).
\end{array}
\]
Constant-term division subtracts $c_m(\kappa)$ times the raw weight
of charge $(1,1)$. In the units $h(1/Q)/\beta^2$, that raw weight
is
\begin{align*}
 &h(1/Q)h(1/(a\kappa))h(a/\kappa)\\
 &\quad+h(\kappa^{-2})\big[
 h(a\kappa)h(1/(aQ\kappa))+h(\kappa/a)h(a/(Q\kappa))\big].
\end{align*}
The coefficient of $h(\kappa^{-2})$ in the difference vanishes at
$\kappa=1$. This cancels the pole for every $m\ge1$ in the first winding.
Putting $\kappa=e^v$ and using
$h(e^{-2v})=(1-\beta)/(2v)+O(1)$ gives $b_m=c_m g(Q^m)$, where
\begin{align*}
 \frac{\beta^2 g(x)}{h(1/Q)}
 &=h(a)h(1/(Qx))h(x/a)+h(a/(Qx))h(x)h(1/a)\\
 &\quad-h(1/Q)h(1/a)h(a)\\
 &\quad+(1-\beta)h(a)h(1/(aQ))\big[d(a/x)-d(a)\big]\\
 &\quad+(1-\beta)h(a/Q)h(1/a)\big[d(1/x)-d(a/Q)\big].
\end{align*}

For $m\ge2$ the coefficient of $p y^m$, divided by $c_m$, is the
following rational identity at $x=Q^m$:
\begin{align*}
 A_0(x)\big[g(x)-g(x/Q)\big]
 &= A_1(Qx)R(Qx)
 -\frac{A_{-2}(x/Q^2)}{R(x)R(x/Q)}
 +e\big(1-1/R(x)\big).
\end{align*}
Substituting the displayed expression for $g$ and
$d(v)=(1-\beta)v/((1-v)(1-\beta v))$ and clearing denominators
gives zero for the difference in $\mathbb Q(a,Q,t,x)$.
At $m=1$ the same substitution, with $b_0=c_{-1}=0$, gives
\[
 A_0(Q)R(Q)g(Q)=A_1(Q^2)R(Q^2)R(Q)+e(R(Q)-1).
\]
The ancillary files check the cleared identities in
$\mathbb Q(a,Q,t,x)$ and, separately, the four rows of the table at
finite $\kappa$ for $1\le m\le14$ and the endpoint diagrams. There are no terms of degree less than
$-1$ in $y$ at order $p$.

At degree two write $f_{k,m}=[p^k y^m]f$. Cyclically interchanging
the two colors gives $f_{k,-m}(a)=f_{k-m,m}(a^{-1})$ for $m>0$.
The $y^0$ coefficient of the equation determines the second energy.
\[
 \epsilon_2=-A_{-1}(1/Q)b_1(a^{-1})-A_1(Q)b_1(a)
               +e\big(b_{-1}+c_1\big),
\]
where $b_1(a)=R(Q)g(Q)$ and $b_1(a^{-1})$ means the same expression
after inverting $a$.

For $m\ge0$, let $H_{k,m}$ be the raw weight at
$(m+k,k)$ divided by $c_m(\kappa)$. The quadratic coefficient,
in the same units and before the stationary limit, is
\[
 H_{2,m}-H_{2,0}-H_{1,0}(H_{1,m}-H_{1,0}).
\]
This subtraction uses the linear term in $\log\kappa$ of
$H_{1,m}-H_{1,0}$. For a direct check, expand $H_{2,m}-H_{2,0}$ through the
constant term in $\log\kappa$, retaining both possible pole orders.
Subtract the product displayed above before setting $\kappa=1$.
The two pole coefficients vanish. For $m\ge4$, divide
\eqref{eq:ers-laumon-theta-recursion} at $k=2$ by $c_m$ and
use $c_j/c_{j-1}=R(Q^j)$ to reduce every shifted row to a rational
function of $x=Q^m$. There are fourteen stable tails at winding
two and four at winding one, counted below. For $-2\le m\le3$
use the actual diagrams and cyclic exchange for negative $m$.
The zero mode fixes $\epsilon_2$. The ancillary files implement
these tests modulo $p^3$ over $\mathbb Q(a,x)$ at
$(Q,t)=(1/2,1/3),(2/3,3/5)$ and give a separate symbolic
calculation with $Q,t$ indeterminate.

\input{sections/laumon-rank-two-bulk-normalization}

\paragraph{An all-orders recurrence in rank two.}
In rank two this argument gives a finite algebraic test at any
\emph{fixed} instanton degree $k$. For charge $(m+k,k)$, every
first-color box outside the top row of the first partition is paired
with the second-color box directly above it. There are at most $k$
such pairs. The top row therefore has length $m+j$ with
$0\le j\le k$, and the two remaining diagrams have at most $2k$
boxes in total. For $m\ge k$ the admissible tails are independent of
$m$. In the Nekrasov products of Definition~1.1 the only strings of
unbounded length arise from the difference of the first and second
row lengths of the first partition. They have the arguments of the
two products in $c_m(\kappa)$, with their beginning and end shifted
by bounded integers. Dividing by $c_m(\kappa)$ cancels the common
strings. The other factors depend on $m$ only through $Q^m$. Thus
each fixed tail contributes a rational function of $x=Q^m$ and
$\kappa$. Constant-term division involves the same relative exponent
$m$ at lower instanton degrees. By Theorem~\ref{thm:ers-laumon-stationary}
the quotient is regular at $\kappa=1$ for each $m$. A negative Laurent
coefficient of the stable expression is rational in $x$ and vanishes
at infinitely many $Q^m$. It therefore vanishes identically.

We now apply \eqref{eq:ers-laumon-theta-recursion} in arbitrary degree.
The number of stable partition pairs at winding $k$ is the coefficient
of $v^k$ in $\prod_{d\ge1}(1-v^d)^{-4}$. Indeed the tail below the
first row of the first partition and the entire second partition both
start their columns in the second color. A column of height $2d-1$ or
$2d$ contributes $d$ boxes of that color. The two diagrams therefore
give four independent column multiplicities for each $d$. The counts
through degree four are $1,4,14,40,105$, starting at degree zero.

\input{sections/laumon-uniform-induction}
\input{sections/laumon-rank-two-macdonald-induction}

\input{sections/laumon-rank-two-fourth-winding}
\input{sections/laumon-integer-bloch}
\input{sections/laumon-integer-geometry}
\input{sections/laumon-integer-boundary}
\input{sections/laumon-rank-two-fifth-winding}
\input{sections/laumon-integer-support}

%% file: sections/laumon-stationary-regularity.tex
\paragraph{The coefficientwise stationary limit in every degree.}
\begin{theorem}\label{thm:ers-laumon-stationary}
For generic $Q,t,s$ the quotient $f_\kappa/\operatorname{CT}_X f_\kappa$
has a coefficientwise limit at $\kappa=1$ in the cyclic chamber in
every rank. With the same affine numerator the uninserted bulk
denominator specified below gives the same line up to a regular
invertible scalar in $p$.
\end{theorem}
This is a formal assertion about the Laumon series. No uniform convergence
in the chamber variables is asserted.

Write $\epsilon=\log\kappa$ and $\beta=Q/t$. For each framing color $a$
and width $w\ge1$, uniquely write the multiplicity of rows of length $w$
in $\lambda^{(a)}$ as $r_{a,w}+N n_{a,w}$ with
$0\le r_{a,w}<N$. The remainders form a tuple of partitions $\sigma$.
Inserting $N$ rows of width $w$ contributes $p^w$ to the cyclic
monomial, regardless of the rows above it. The rows below it keep their
colors. In a coefficient of fixed total cyclic degree only finitely many
widths can enter. All polynomial degree assertions below may therefore
be read for any finite list of pairs $(a,w)$, keeping the other
$n_{a,w}$ zero.

Let $W_\sigma(n;\epsilon)$ denote the summand with the cyclic monomial
removed, including the factor $(t/Q)^{\sum|\lambda^{(a)}|}$.
Write $W_\sigma(0;\epsilon)$ for the original remainder weight.
We claim that there are nonzero rational functions $c_{a,w}$ independent
of $\sigma$ such that
\[
 \frac{W_\sigma(n;\epsilon)}{W_\sigma(0;\epsilon)}
 =
 \prod_{a,w}\frac{(c_{a,w}/\epsilon)^{n_{a,w}}}{n_{a,w}!}
 \exp\!\left(\sum_{j\ge1}\epsilon^j P_{j,\sigma}(n)\right),
\]
where $P_{j,\sigma}(0)=0$, $\deg P_{j,\sigma}\le j+1$, and
$\deg(P_{j,\sigma}-P_{j,\varnothing})\le j$. Degrees are total
degrees in all the multiplicities $n_{a,w}$.

To prove the claim, first consider the complete tangent character
before applying its multiplicative Euler factors. With $d_{i,l}$ as in
\cite[Proposition~3.2]{QEllShiraishi}, set
\[
 A_i=\sum_{l\le i}\kappa^{l-i}s_l(1-Q^{-d_{i,l}}),
 \qquad B_i=\sum_{l\le i}\kappa^{i-l}s_l^{-1}(1-Q^{d_{i,l}}).
\]
These quantities are periodic in $i$. The tangent character obtained from the denominator weights in
\cite[Definition~1.1]{QEllShiraishi} is
\[
 \frac{Q}{1-Q}\sum_{i=1}^N
 \left[-A_i(\kappa B_{i-1}-B_i)+\kappa s_i B_{i-1}-s_i^{-1}A_i\right].
\]
The two quadratic terms here have reversed signs relative to the
display in \cite[Proposition~3.2]{QEllShiraishi}. For instance a
single box of the first color in rank two has denominator weights
$Q^{-1}$ and $s_1/(\kappa Qs_2)$. Inverting them gives the tangent
character $Q+\kappa Qs_2/s_1$. The printed signs instead give
$2-Q+\kappa Qs_2/s_1$.

We verify the signs directly from the two products in
\cite[Definition~1.1]{QEllShiraishi}.\phantomsection\label{page:laumon-periodic-characters}
Extend the framings and partitions periodically. A box in framing
$l$, row $i-l+1$ and column $c+1$ has color $i\bmod N$ and
weight $u_l^2 Q^c$, where $u_l^2=\kappa^{-l}/s_l$. Put
\[
 d_{i,l}=\lambda^{(l)}_{i-l+1},\qquad
 S_d=\sum_{c=0}^{d-1}Q^c,\qquad
 F_{i,l}=u_l^2 S_{d_{i,l}},\qquad
 V_i=\sum_{l\le i}F_{i,l}=\frac{\kappa^{-i}B_i}{1-Q}.
\]
The star inverts each weight. If $D_1,D_2$ are the sums of denominator
weights of the two products, our conventions at the boundaries are
\[
\begin{gathered}
 S_0=0,\qquad d_{i,l}=0\ \text{for an absent row or }l>i,\qquad
 F_{i+N,l+N}=\kappa^{-N}F_{i,l},\\
 V_{i+N}=\kappa^{-N}V_i,\qquad
 V_0=\kappa^N V_N,\qquad u_{N+1}^2=\kappa^{-N}u_1^2,\qquad
 T=(D_1+D_2)^* .
\end{gathered}
\]
Sum over $1\le i\le N$ below. A drop at row $i-l+1$ in the first
product pairs with row $i-l'+1$ in framing $l'$. In the second
product the drop is at row $i-l'+1$ and the partner is at row
$i-l+2$ in framing $l$. The congruences are absorbed by the choice
of integral lifts of $l,l'$. Expanding the two finite strings gives
\[
\begin{aligned}
 D_1&=\sum_i\sum_{l\le l'\le i}
  \frac{u_l^2}{u_{l'}^2}Q^{-d_{i,l'}}
       (S_{d_{i,l}}-S_{d_{i+1,l}}),\\
 D_2&=\sum_i\sum_{l'<l\le i+1}
  \frac{u_l^2}{Q u_{l'}^2}Q^{d_{i+1,l}}
       (S_{d_{i,l'}}^*-S_{d_{i+1,l'}}^*).
\end{aligned}
\]
Substitute $Q^{-d}=1-(1-Q^{-1})S_d^*$ and $Q^d=1-(1-Q)S_d$.
Reindex the terms involving row $i+1$ by one, translating both
framings by a period when crossing the cut. The linear terms
telescope at $l'=i$ and $l=i+1$, respectively. The two ordered
ranges give
\[
\begin{aligned}
 D_1&=\sum_i\frac{V_i}{u_i^2}
 +(1-Q^{-1})\sum_i\sum_{l\le l'\le i}
 F_{i,l}(F_{i-1,l'}^*-F_{i,l'}^*),\\
 D_2&=\sum_i\frac{u_{i+1}^2}{Q}V_i^*
 +(1-Q^{-1})\sum_i\sum_{l'<l\le i}
 F_{i,l}(F_{i-1,l'}^*-F_{i,l'}^*).
\end{aligned}
\]
Here $F_{i-1,i}=0$. Together the quadratic terms give
$(1-Q^{-1})\sum_i V_i(V_{i-1}^*-V_i^*)$ as in the diagonal Ext
character of \cite[(4.20)]{QEllNegut}. Substituting
$V_i^*=\kappa^i A_i/(1-Q^{-1})$ and inverting the denominator
weights gives the claimed tangent character. As an independent
check, the ancillary files compare both ordered sums, character by
character, with the two original strings for all tuples of total
size at most six in ranks two through five.

At order $\epsilon^j$ each of $A_i,B_i$ is polynomial in $n$ of degree
at most $j+1$. Its part of degree $j+1$ is independent of both $i$
and $\sigma$. Indeed, in color $a$ the sequence $i-l$ samples the
zero-based row indices in one residue class modulo $N$. For width $w$
the interval begins at
$N\sum_{v>w}n_{a,v}+\sum_{v>w}r_{a,v}$ and has length
$Nn_{a,w}+r_{a,w}$. The sampled $j$th powers sum along an arithmetic
progression of step $N$, with $n_{a,w}$ or $n_{a,w}+1$ entries.
The changes of either endpoint due to the remainders and to the residue
class are bounded integers, independent of $n$. Faulhaber's formula
therefore gives both degree assertions. This works separately in each
Laurent character of $Q$ and the framing.

It follows that $[\epsilon^l](\kappa B_{i-1}-B_i)$ has degree at most
$l$. In a product with $[\epsilon^h]A_i$ its possible degree $h+l+1$
can come only from the common highest homogeneous part of
$[\epsilon^h]A_i$. After summing over $i$ the remaining difference is
$(\kappa-1)\sum_i B_i$, whose degree-$l$ part at order $\epsilon^l$
is independent of $\sigma$. This proves the degree bound $j+1$ and
independence of its highest part for order $\epsilon^j$ of the full
tangent character. The linear terms have the same properties. For a
fixed finite list of widths the $Q$ and framing characters that occur
belong to a finite set independent of $n$. The factor $1-Q$ in this
presentation divides the numerator termwise through a factor
$1-Q^{\pm w}$, so the bounds hold character by character.

For a fixed nontrivial limiting weight $M$, the order-$j$ coefficient
of the logarithm of the normalized Euler factor for a weight
$M e^{h\epsilon}$ is a rational function of $M,\beta$ times $h^j$.
The sum of these $j$th moments, with multiplicities, is $j!$ times
the coefficient of $M\epsilon^j$ in the tangent character. At order
zero the tangent multiplicities are affine-linear in $n$, with linear
part independent of $\sigma$. These weights therefore give a product
of powers of constants at leading order and the required polynomials
at each higher order. Inverting all tangent weights to form the Euler
factors has the same moment bounds.

It remains to treat the weights specializing to one. From the
self-pairs in \cite[Definition~1.1]{QEllShiraishi}, the corresponding
denominators contributed by a block of $r_{a,w}+N n_{a,w}$ identical
rows are exactly $1-\kappa^{-Nb}$ for $1\le b\le n_{a,w}$.
Indeed the zero $Q$-exponent must come from the last row of its block
and a row $Nb-1$ places above it. All other denominator factors have
nontrivial limiting character at generic $Q,s$. Hence the leading
contribution of this block is
$((1-\beta)/(N\epsilon))^{n_{a,w}}/n_{a,w}!$.
After dividing by these leading factors, the logarithmic coefficient
of $\epsilon^j$ is a constant times
$\sum_{b=1}^{n_{a,w}}b^j$, of degree $j+1$ and independent of the
remainder. Combining these calculations with the scalar per box proves
the claim. The remainder weight itself is regular and nonzero at
generic parameters.

For clarity, let $G_\sigma(p;\epsilon)$ be the sum over $n$ of the
displayed quotient multiplied by $\prod_{a,w}p^{w n_{a,w}}$.
We show directly that $G_\sigma/G_\varnothing$ is regular. Temporarily
label the $n_{a,w}$ objects of each type $(a,w)$, giving each object
the weight $c_{a,w}p^w/\epsilon$. The factorials above divide by
permutations of labels within each type. Expand the polynomials in the
basis $\prod_{a,w}\binom{n_{a,w}}{m_{a,w}}$. This monomial in the
binomial basis counts subsets of $b=\sum m_{a,w}$ objects of prescribed
types. In the exponent involving $P_{j,\varnothing}$ such a subset
can occur only for $j\ge b-1$. In the difference involving
$P_{j,\sigma}-P_{j,\varnothing}$ it can occur only for $j\ge b$.
There are no empty subsets because the polynomials vanish at $n=0$.

For each subset, expand its exponential as one plus its positive-order
part. Regard a chosen contribution of the first kind as a hyperedge
on its $b$ objects, and one of the second kind as a hyperedge on the
$b$ objects together with one distinguished vertex representing
$\sigma$. Each edge on $v$ vertices carries at least $v-1$ powers
of $\epsilon$. A component disjoint from the distinguished vertex
has exactly the weights appearing in $G_\varnothing$. Separating
the component of the distinguished vertex therefore gives a factor
$G_\varnothing$ in $G_\sigma$. Explicitly, distributing the labels
of each type between the distinguished component and its complement
turns $1/n_{a,w}!$ into the product of the two reciprocal factorials.
This also accounts for isolated objects. For a connected component
with the distinguished vertex and $b$ other vertices, the sum of
$v-1$ over its edges is at least $b$, since each edge decreases the
number of connected components by at most $v-1$. Its weight is regular even after
including the $b$ object weights $\epsilon^{-1}$. This proves the
regularity of $G_\sigma/G_\varnothing$ coefficient by coefficient.

Finally $f_\kappa/G_\varnothing$ is the sum of these regular quotients
times the remainder weights and their cyclic monomials. Each coefficient
is a finite sum. Since $G_\varnothing$ depends only on $p$ and the
equivariant parameters, its removal commutes with position-constant-term
extraction. The resulting constant term has coefficient one at $p=0$,
so division by it preserves stationary regularity. This proves the
coefficientwise assertion for Shiraishi's normalization. The eigenvalue
equation places conditions on the resulting finite parts which do not
follow from this argument.

One also obtains the precise pole order of the constant coefficients
predicted in \cite[Conjecture~1.12(2)]{QEllShiraishi}. In degree $p^d$
a pole of order $d$ requires $d$ inserted groups of rows, all of width
one, and the empty remainder. Its leading Laurent coefficient is
$(\sum_a c_{a,1})^d/d!$. It is generically nonzero since, as $\beta$ tends
to one, every nontrivial Euler factor in a single group tends to one,
and $c_{a,1}=(1-\beta)/N+O((1-\beta)^2)$. Thus the pole order is
exactly $d$ for $d\ge1$. This assertion concerns individual
coefficients and requires no analytic continuation of their sum.

\paragraph{A recursion for the finite parts.}
The same counting gives a formula for the stationary weights using only
the highest homogeneous parts of the polynomials in the proof. Write
$[P]_d$ for the homogeneous part of total degree $d$ and put
\[
 U(z)=\sum_{j\ge1}[P_{j,\varnothing}]_{j+1}(z),\qquad
 V_\sigma(z)=\sum_{j\ge1}[P_{j,\sigma}-P_{j,\varnothing}]_j(z).
\]
Here the coordinates are indexed by the pairs $i=(a,w)$, with
$w_i=w$. In increasing powers of $p$ one can successively solve
\[
 T_i=c_i p^{w_i}\exp\!\bigl((\partial_i U)(T)\bigr),\qquad
 \left.\frac{G_\sigma}{G_\varnothing}\right|_{\kappa=1}
   =\exp\!\bigl(V_\sigma(T)\bigr).
\]
For any fixed power of $p$ one may set the variables of larger width
to zero, so only finite systems are needed. Indeed, the constant term
in $\epsilon$ of a connected contribution with $b$ objects requires
equality in $\sum_e(|e|-1)\ge b$. Thus the incidence graph of the
objects, the distinguished vertex, and the chosen edges is a tree.
Each unmarked edge on $d$ objects has weight from $[P_{d-1,\varnothing}]_d$,
and each marked edge on $d$ additional objects has weight from
$[P_{d,\sigma}-P_{d,\varnothing}]_d$. For a monomial $z^\alpha$
in either polynomial, its coefficient multiplied by $\prod_i\alpha_i!$
is the weight of a single edge on a fixed labeled subset. This follows
from the leading term of $\prod_i\binom{n_i}{\alpha_i}$.
Dividing by the factorials of the unordered branches leaves the ordinary
coefficient of $z^\alpha$. At a vertex of type $i$ an unmarked edge
already contains this vertex, which gives the derivative $\partial_i U$.
The incident edges form an unordered set, giving the first exponential.
At the distinguished vertex the edge already includes the mark, giving
$V_\sigma$ and the second exponential. In particular the coefficient
of $p$ in the quotient is $\sum_{w_i=1}c_i(\partial_i V_\sigma)(0)$.
It also follows at once by subtracting the empty-remainder summands with
one object from their counterparts with remainder $\sigma$.
This recursion determines the fixed-point side independently of the
particle difference equation.

\paragraph{Comparison with the bulk denominator in every degree.}
The same regularity holds for the affine Laumon numerator divided by
the uninserted ADHM bulk partition function. In particular,
$\operatorname{CT}_X f_\kappa/Z_{\rm bulk}$ has a regular invertible
stationary limit as a formal series in $p$. Use reciprocal bulk
rotations $Q^{-1},\kappa^{-N}$ and mass $t/Q$, with framings
$a_i=\kappa^{N-i}s_i$. The comparison holds also with $a_i=s_i$.
It concerns the same affine numerator throughout.

For the empty remainder, write each partition as $N$ identical copies
of every row of an ordinary partition $\nu^{(i)}$, so $n_{i,w}$ is now
the ordinary multiplicity of that width. The total bulk degree is
$\sum_{i,w} w n_{i,w}$. In the two products of
\cite[Definition~1.1]{QEllShiraishi} fix an ordered pair of framing
colors $i,j$ and put $d\equiv j-i\pmod N$, $0\le d<N$. With
zero-based row indices, every positive drop in a repeated partition
is at row $J=N(r+1)-1$. In the first product its partner $I$ ranges
over $I=Nl+N-1-d$ with $0\le l\le r$. In the second it ranges over
$I=Nl+d$ with the same bound. Thus the two powers of $\kappa$ are
$N(r-l)+d$ and $N(l-r-1)+d$. All powers of $Q$ and all lengths of the
shifted factorials are those for the ordinary pair
$(\nu^{(i)},\nu^{(j)})$. In other words the ordinary Nekrasov factors
with second parameter $\kappa^N$ acquire just the additional multiplier
$\kappa^d$ in their framing argument $s_j/s_i$. The uncolored factors,
with argument $a_j/a_i$, are the ordinary ADHM Euler factors
\cite[(4.9)--(4.14)]{QEllBKK}. Indeed, writing $u=t/Q$, each of the
$2N\sum_{i,w}wn_{i,w}$ tangent weights $y$ in the reciprocal
convention contributes
\[
  \frac{y-u}{\sqrt u\,(y-1)}
    =\sqrt u\,\frac{1-y/u}{1-y}.
\]
The scalar mass factor $u^{N\sum_{i,w}wn_{i,w}}$ is therefore common
to both sums.

In particular the same-color factors coincide identically. All mixed
factors have a nontrivial framing character. For each ordered pair,
their multiset of monomials differs from the ordinary one by a common
power of $\kappa$ independent of every row multiplicity. Changing such
a power changes the $j$th moment of the exponents by a linear
combination of moments of orders less than $j$. The characterwise
bounds above apply separately to each ordered mixed pair since its
framing ratio determines the pair. Consequently the two weights on
the same multiplicities have identical leading factors, including
the factorials. At order $\epsilon^j$ the difference of their
logarithmic corrections has degree at most $j$ in $n$. This is
exactly the bound for the interactions incident to the
distinguished vertex. Applying the labeled-component argument with
the ordinary bulk weights as the unmarked weights proves regularity of
$G_\varnothing/Z_{\rm bulk}$. Both factors have empty coefficient one.
Together with the preceding argument this proves the comparison.

%% file: sections/laumon-rank-two-third-winding.tex
For example, at $k=3$ the new terms $j=-2,3$ contribute
\[
 A_2(Q^{m+2})c_{m+2}-A_{-3}(Q^{m-3})c_{m-3},
\]
where $c_l=0$ for $l<0$. In particular the constant mode determines
$\epsilon_3$ from the waves at degrees zero, one and two.

%% file: sections/laumon-rank-two-bulk-normalization.tex
\paragraph{Bulk normalization through two instantons in rank two.}
The preceding eigenfunction comparison also applies if the same
affine Laumon numerator is divided by the uninserted ADHM partition
function before the stationary limit. To see this, denote the
position-constant term at finite $\kappa$ by
$1+pA_1+p^2A_2+O(p^3)$ and the bulk partition function by
$1+pB_1+p^2B_2+O(p^3)$. Use the reciprocal bulk rotations
$q_1=Q^{-1}$, $q_2=\kappa^{-2}$, the mass $u=t/Q$, and the
framing $(\kappa s_1,s_2)$ of Shiraishi's Theorem~3.3.
At generic $Q,t,s$ both
\[
 A_1-B_1,\qquad A_2-B_2-B_1(A_1-B_1)
\]
are regular at $\kappa=1$. Thus the change of normalization has a
regular limit with constant coefficient one, modulo $p^3$. It is
independent of the particle positions and preserves the eigenvalue
equations to this order.

This finite calculation establishes regularity of the change of
normalization through $p^2$. The all-orders eigenfunction proof
uses the position-constant normalization and is independent of
this comparison.
For $A_d$ use the partitions of cyclic degrees $(d,d)$ in
\cite[Definitions~1.1--1.2]{QEllShiraishi}. The counts for $d=1,2$
are three and ten. For $B_d$ use ordinary pairs of partitions of
total size $d$. The corresponding counts are two and five.
A box in column $c$, row $j$ of color $i$, with zero-based indices,
has weight $a_iq_1^c q_2^j$. Write $V$ for the sum of box weights
and $W=a_1+a_2$. The bulk tangent character used in the calculation is
\[
 W V^*+q_1q_2 W^* V-(1-q_1)(1-q_2)VV^*.
\]
A tangent weight $y$ contributes $(y-u)/(\sqrt u(y-1))$.
These conventions fix both the degree parameter and the finite
rotation at which the divisions are performed.

For reproducibility, set $x=s_2/s_1$ and $\epsilon=\kappa-1$.
After removing the common monomial $u^{2d}$, each summand in a degree
$d$ comparison is a product
$\prod(1-C\kappa^h)^n$, where $C=Q^it^jx^k$.
For $C\ne1$ its individual factor has leading term $(1-C)^n$
and relative linear coefficient $-nhC/(1-C)$. For $C=1$ and
$h\ne0$ the leading term is $(-h\epsilon)^n$ and the relative
linear coefficient is $n(h-1)/2$. After identical factors have been
canceled at finite $\kappa$, each product has pole order at most
$d$. These rules suffice to extract all negative powers at $d\le2$.
To compare like terms use $1-C^{-1}=-C^{-1}(1-C)$, choosing the
lexicographically positive exponent triple for each binomial.
The ancillary calculation gives the following counts. A group
consists of terms with the same Laurent monomial and powers of all
the same binomials.
\[
\begin{array}{c|r|r}
 \text{coefficient in the quotient}&\text{terms}&\text{groups}\\ \hline
 {[p\epsilon^{-1}]}   &4&2\\
 {[p^2\epsilon^{-2}]} &14&3\\
 {[p^2\epsilon^{-1}]} &148&30
\end{array}
\]
Within each group the sum of the rational numerical multipliers is
zero. This computation takes place in $\mathbb Q(Q,t,x)$.
For comparison, keeping the bulk framing $(s_1,s_2)$ fixed before
the limit gives the same vanishing. In that convention the last row
has $124$ terms in $30$ groups. The individual finite parts can
depend on the choice of lift of the framing. No equality of the two
normalizing factors is used.

%% file: sections/laumon-uniform-induction.tex
\paragraph{The zero and negative modes in the induction.}
At every positive instanton degree the constant mode of the equation
determines the energy using only the wave at strictly smaller instanton
degrees. This uses a symmetry of the Laumon sum itself. Rotating the
two colors in \cite[Definition~1.2]{QEllShiraishi} exchanges the
sector variables $y,p/y$ and sends $a=s_1/s_2$ to $a^{-1}$.
The position-constant term has the same symmetry at finite $\kappa$.
Consequently
\[
 f_{k,-n}(a)= f_{k-n,n}(a^{-1}),\qquad n>0,
\]
by Theorem~\ref{thm:ers-laumon-stationary}, with a coefficient of
negative instanton degree understood to vanish. The normalized
particle eigenfunction has the same symmetry. Indeed the change
$y\mapsto p/y$ exchanges the two shifts, and after exchanging the
framings the normalized branch is unique. Thus its negative modes
also require no new wave coefficient at degree $k$. Put $T_n=n(n+1)/2$ and $\beta=Q/t$. Pairing $j=n$
with $j=-n$ in the constant mode of the theta-cleared equation gives,
for $k\ge1$,
\begin{align*}
 \epsilon_k(a)={}&
 \sum_{\substack{n\ge1\\T_n\le k}}(-1)^n
 \Big\{(a\beta^{-n}+\beta^n) f_{k-T_n,n}(a)
       +(a\beta^n+\beta^{-n}) f_{k-T_n,n}(a^{-1})\\
 &\hspace{16mm}-
 \sum_{\ell=0}^{k-T_n}\epsilon_\ell(a)
   \big(f_{k-T_n-\ell,n}(a)+f_{k-T_n-\ell,n}(a^{-1})\big)\Big\}.
\end{align*}
Indeed $f_{k,0}=0$ for $k>0$, so $j=0$ contributes exactly
$-\epsilon_k$. For $j>0$ the reflection adds $j$ to $h_j$, giving
$h_j+j=T_j$. Starting with $\epsilon_0(a)=a+1$, the formula implies
$\epsilon_k(a)=a\epsilon_k(a^{-1})$ by induction. In particular
$\epsilon_k$ only involves wave coefficients of lower winding. The
ancillary calculations work this out at $k=3,4$, including the
exceptional row lengths.

Moreover, substituting $y\mapsto p/y$ in the theta-cleared residual
exchanges its two shift terms. In our convention
$\Theta_p(z)=(z;p)_\infty(p/z;p)_\infty$, so
$\Theta_p(p/z)=\Theta_p(z)$ exactly. The factor $(p;p)_\infty$
in the triple product is independent of $z$.
With the energy just found, the resulting residual equals $a$ times
the residual at $a^{-1}$. Hence every negative-mode equation in the
degree-$k$ step follows from a strictly lower degree. The independent
equations at that step have $m>0$.

\paragraph{A pole criterion for the positive modes.}
Suppose the geometric wave has been identified through degree $k-1$.
At sufficiently large $m$, divide the coefficient of $p^k y^m$ by
$c_m$. Write $x=Q^m$ and $g_k(x)=f_{k,m}/c_m$ for the candidate
rational function produced by the stationary partition sum. The
terms at the current degree give
$A_0(x)(g_k(x)-g_k(x/Q))$. This follows from the two terms
$j=0,1$ and $A_0(x)R(x)=A_{-1}(x/Q)$. Every remaining term is
known from smaller degrees and the preceding formula for
$\epsilon_k$. On dividing by $A_0(x)$ the required difference
therefore has a prescribed rational value $H(x)$.

This condition can be tested on poles. Over an algebraic closure of
$\mathbb Q(a,Q,t)$, expand a rational function as a Laurent polynomial
and principal parts in $(1-x/c)^{-j}$ with $c\ne0$. Write
$b_{c,j}$ for the coefficient of $(1-x/c)^{-j}$ in $H$.
For $H$ to be of the form $g(x)-g(x/Q)$, its Laurent polynomial
must have zero constant term and for each multiplicative orbit
$Q^{\mathbb Z}c$ and $j\ge1$ one must have
\[
 \sum_{d\in Q^{\mathbb Z}c} b_{d,j}=0.
\]
These conditions are sufficient. Multiplication of a pole by $Q$
moves its normalized principal part to the next point on its orbit.
The coefficients of a rational primitive are therefore the successive
partial sums of the $b_{d,j}$ along the orbit, which have finite
support precisely under the displayed condition. Each Laurent
monomial $x^d$ with $d\ne0$ is integrated by dividing by
$1-Q^{-d}$. For generic $Q$ the only rational function invariant
under $x\mapsto x/Q$ is constant. Matching that constant at an
ordinary boundary coefficient fixes the solution.

Thus a uniform proof by residues would have to show that the
normalized Laumon sum gives these prescribed principal parts and
Laurent polynomial in every degree, as well as the finite boundary
coefficients where the tail formula cannot be specialized. The
spectral recurrence constructs the required primitive independently
of this geometric identification.

\paragraph{Finite interpolation in the coupling.}
There is a uniform degree bound for a second way to certify the
positive-mode identity. Fix $k\ge1$ and put $L=k+1$. For $m$ in the
stable range, divide the degree-$k$ residual at $y^m$ by $c_{m-L}$.
The result is a Laurent polynomial in $\beta=Q/t$ with exponents in
$[-(3k+1),3k+1]$ and coefficients rational in $a,Q,x=Q^m$. Thus
$6k+3$ distinct nonzero values of $\beta$ suffice if the identity at
each value is proved with $a,Q,x$ indeterminate. At degree three
the bound is $21$. For individual boundary modes the unscaled
degree-$k$ residual at $m\ge0$ has exponents in $[-(m+2k),m+2k]$.

Here is the divisibility underlying the stable bound. At finite
$\kappa$, consider charge $(n+d,d)$ with $n\ge d$. Write
$\lambda,\mu$ for its two partitions. The first row has
$\lambda_1\ge n$, and $\lambda_2,\mu_1\le d$ since their boxes
belong to the second color. The first product in
\cite[Definition~1.1]{QEllShiraishi} for the first self-pair
contains $h(Q^{-i})$ for $1\le i\le n-d$. For the ordered pair
with framing ratio $a$, the equal row indices in the second product
have rotation $\kappa^{-1}$. In row $r$ their $Q$-exponents form
the integer interval
\[
 [\mu_r-\lambda_r,\ \mu_r-\lambda_{r+1}).
\]
The first interval starts at or below $-(n-d)$ and the next starts
at or below the preceding right endpoint. The right endpoint
reaches zero or a positive integer by the last row of $\lambda$.
Taken together the intervals cover every exponent from $-(n-d)$ to
$-1$. This supplies all $h(a Q^{-i}/\kappa)$ in the one-row
coefficient $c_{n-d}(\kappa)$. For a tuple with $S$ boxes there are
$2S$ Euler factors. Indeed, for a drop in row $r$ of either partition
the sum over partner colors counts $r$ allowed partners in each of
the two products. Summing the drops with multiplicity $2r$ gives
$2S$. Each factor has numerator linear in $\beta$ and denominator
independent of $\beta$, and the scalar per box is $\beta^{-1}$.
Removing a common one-row coefficient of length $u\le n-d$ therefore
leaves exponents in $[-(n+2d-u),n+2d-u]$. The same bound holds
after constant-term division. Each term in the division combines a
coefficient of charge $(n+d',d')$ with balanced coefficients of
total instanton degree $d-d'$. The reciprocal of the balanced
series has constant term one and is expanded by geometric series
in $p$ here. Its degree-$(d-d')$ terms are products of raw balanced
weights and add at most $2(d-d')$ to either exponent bound.
This entire division is performed with $c_u(\kappa)$ removed at
finite rotation. The remaining Euler denominators are independent
of $\beta$, so taking a Laurent coefficient in $\log\kappa$
preserves the bound. At generic parameters $c_u(1)\ne0$, and
regularity of the constant-term-normalized wave identifies the
finite part with $f_{d,n}/c_u(1)$.

For a theta index $j$ put $n=m-j$ and $d=k-h_j$. Since
$j-h_j\le1$, we have $m-L\le n-d$ for every contributing $j$.
The two shift factors add at most $|j|$ to the upper absolute
exponent, giving at most $L-j+2(k-h_j)+|j|\le L+2k$.
The constant-mode recurrence gives exponents in $[-2\ell,2\ell]$
for $\epsilon_\ell$ by induction. Indeed, its $n$th pair has a
shift contribution of absolute exponent at most
$2(\ell-T_n)+2n\le2\ell$. A product involving a previous
$\epsilon_i$ has bound $2i+2(\ell-T_n-i)+n\le2\ell$.
The energy terms in the residual thus have bound $L+2k$, since
$-j-2h_j=-j^2$. The argument without a common
one-row factor gives the boundary bound using the total number of
boxes, which is $m-j+2d$ whenever the coefficient is supported.
Finally multiply the rational stable residual by $\beta^{3k+1}$
and interpolate in $\beta$ from $6k+3$ generic distinct values over
$\mathbb Q(a,Q,x)$. The polynomial obtained agrees with the
multiplied residual at every sufficiently large $x=Q^m$, by the
bound just proved. Since these are infinitely many distinct points,
the equality holds in the rational function field. This gives the
claimed interpolation count.

For the all-orders argument we take $t=Q^{r+1}$, $r=1,2,\ldots$.
The resulting $\beta=Q^{-r}$ are distinct in $\mathbb Q(Q)$, and
the one-row divisor above is nonzero at generic framing. At each
winding $k$ it suffices to establish the full position-dependent
identity at all $r\ge 2k$. Proposition~\ref{prop:ers-laumon-integer-strip}
reduces the comparison to $k-1$ positive exponents.
Proposition~\ref{prop:ers-laumon-framing-induction} proves it
uniformly by exchanging the framings.

%% file: sections/laumon-rank-two-macdonald-induction.tex
\paragraph{Induction in the trigonometric Macdonald basis.}
There is an independent way to construct the rational function which the
positive Laumon modes must reproduce. It gives a finite-dimensional
calculation at each order, even for nonintegral spectral weight.
Remove the center-of-mass character, put $z^2=X_1/X_2$, $h^2=Q$ and
$u=\lambda_1-\lambda_2$, so $a=tQ^u$. The trigonometric wave of
leading degree $u$ is
\[
 \phi_u(z)=z^u\sum_{m\ge0}c_m(a)z^{-2m},\qquad
 C(z)=\frac{1-tz^2}{1-z^2},\qquad (T\phi)(z)=\phi(hz).
\]
Here $c_m(a)$ is the one-row product in
Theorem~\ref{thm:ers-laumon-rank-two}. On these waves
$C(z)T+C(z^{-1})T^{-1}$ has eigenvalue $t h^u+h^{-u}$.
Restoring the center-of-mass character multiplies the relative energy
by $Q^{(\lambda_1+\lambda_2)/2}$, giving $s_1+s_2$ at $p=0$.
Multiplication by $M=z+z^{-1}$ satisfies
\[
 M\phi_u=\phi_{u+1}
    +\big(1+c_1(a)-c_1(Qa)\big)\phi_{u-1}.
\]
Indeed, at nonnegative integral $u$ the one-row product terminates,
and for $u\ge1$ the identity is the rank-one Macdonald Pieri rule
\cite[Ch.~VI, \S6]{MacdonaldBook}. The coefficient shown follows by
comparing $z^{u-1}$. For each relative degree both sides are rational
in $a$, so the identities at $a=tQ^u$ imply the formula at generic $a$.

For the two shift terms set
\[
 L_n=z^n C(z)T+z^{-n} C(z^{-1})T^{-1},\qquad n\in\mathbb Z .
\]
Then $ML_n=L_{n+1}+L_{n-1}$ and
$L_nM=hL_{n+1}+h^{-1}L_{n-1}$. Solving these two equations,
starting with the diagonal action of $L_0$, shows that $L_n\phi_u$
uses only $\phi_{u+d}$ with $|d|\le |n|$ and $d\equiv n\pmod2$.
The coefficient multiplying $C(z)T$ in the elliptic deformation is
\[
 \prod_{r\ge1}
 \frac{(1-tp^rz^2)(1-p^r/(tz^2))}
      {(1-p^rz^2)(1-p^r/z^2)}.
\]
Its coefficient of $p^j$ is a Laurent polynomial in $z^2$ supported
in $[-j,j]$. In the other shift term one inverts $z$.
Consequently the coefficient of the operator at $p^j$ is a linear
combination of $L_{2l}$ for $|l|\le j$.

It follows by induction that the coefficient of the particle
eigenfunction at $p^k$ is a linear combination of the $2k+1$ waves
$\phi_{u+2l}$ with $|l|\le k$. In fact the right side of the
order-$k$ perturbation equation belongs to this span by the preceding
support bound. Its $\phi_u$ component fixes the energy correction.
For $l\ne0$ one divides by
\[
 t h^{u+2l}+h^{-u-2l}-t h^u-h^{-u},
\]
which is nonzero at generic framing. The free $\phi_u$ coefficient
is fixed by the zero position-constant term after removal of $z^u$.
This proves the assertion at $k$, starting from $\phi_u$ at $k=0$.

In particular, write $v_{k,l}$ for the thus determined coefficients.
For $m\ge k$ the normalized relative coefficient of the particle
eigenfunction is the rational function of $x=Q^m$ given by
\begin{equation}\label{eq:ers-laumon-pieri-target}
 \sum_{l=-k}^{k}v_{k,l}\,
       \frac{c_{m+l}(Q^{2l}a)}{c_m(a)} .
\end{equation}
Rationality follows by canceling common factors in the two finite
products for $c$. Their endpoints differ by fixed integers. For
$m<k$ the same expression before division is valid with $c_i=0$ for
$i<0$. Thus the particle side supplies a rational solution of the
positive-mode difference equation at every degree. On the Laumon
side the required identity is that the normalized sum over partition
tails equals \eqref{eq:ers-laumon-pieri-target}, with the indicated
boundary values. More explicitly, Theorem~\ref{thm:ers-laumon-stationary} gives the
geometric side by summing
$W_\sigma(0;0)\exp(V_\sigma(T))$ times the cyclic monomial of
$\sigma$ and dividing by the position-constant term of that sum.
Both sides can thus be computed from lower degrees using different
recursions. A direct comparison would require an identity relating the
row multiplicities in the first recursion to the Pieri coefficients
in the second. Proposition~\ref{prop:ers-laumon-framing-induction}
proves the comparison instead by exchanging the two framing weights.
Regularity and color symmetry alone do not imply it. For example, adding $p^k(y+p/y)$ to the stripped
wave preserves its constant term and its symmetry while changing
its degree-$k$ positive mode.

%% file: sections/laumon-rank-two-fourth-winding.tex
\paragraph{A finite interpolation check.}
At winding four the Laurent bound above gives degree at most $26$
after clearing a monomial in $\beta$. The ancillary calculation uses
the interpolation set
\begin{equation}\label{eq:ers-quartic-grid}
 \{Q^{-r}:1\le r\le5\}\ \cup\ \{b,b^{-1}: b\in
 \{-3,-2,2,3,4,5,7,11,13,17,2/3\}\}.
\end{equation}
There are $27$ distinct values over $\mathbb Q(Q)$. We evaluate
the five powers of $Q$ and the eleven listed constants directly.
The other eleven values follow by inversion. The involution
$(Q,a,\kappa,\beta)\mapsto(Q^{-1},a^{-1},\kappa^{-1},\beta^{-1})$
pairs the constant evaluations, since
$h_{\beta^{-1}}(M^{-1})=\beta^{-1}h_\beta(M)$ for
$h_\beta(M)=(1-\beta M)/(1-M)$. The finite calculations verify
vanishing of the residual at the exceptional modes and as a rational
function of $Q^m$ for the remaining modes.

%% file: sections/laumon-integer-bloch.tex
\paragraph{The integer-coupling equation on the elliptic curve.}
At $t=Q^{r+1}$, $r\ge1$, the particle side of the proposed
interpolation can be constructed at every order from $r$ evaluations.
Put $c=aQ^r$ and multiply the stripped wave by the product
\[
 B_r(y)=\prod_{i=-r}^r\Theta_p(Q^iy),\qquad g(y)=B_r(y)f(y).
\]
The two ratios $B_r(y)/B_r(Q^{\pm1}y)$ telescope.
Consequently the equation for $g$ is
\begin{equation}\label{eq:ers-integer-lame}
 a\Theta_p(Q^r y)g(y/Q)+\Theta_p(Q^{-r}y)g(Qy)
       =(E_1/s_2)\Theta_p(y)g(y).
\end{equation}
This is the difference Lam\'e operator with integer parameter, written
in multiplicative variables and with the chamber character removed.
Its algebraic integrability and its description by theta-function
eigenvectors are due to Krichever and Zabrodin and to Felder and
Varchenko \cite{KricheverZabrodinRS,FVB,FVIntegerLame}.
Here the ordered framing selects a specific branch at $p=0$.

For generic $a,Q$, this branch is characterized, up to an overall
scalar, by the two conditions
\begin{equation}\label{eq:ers-integer-resonance}
 g(py)=\mu^{-1}y^{-r}g(y),\qquad
 g(Q^j)=c^j g(Q^{-j})\quad(1\le j\le r),
\end{equation}
where $g$ is holomorphic on $\mathbb C^\times$ and the nonzero
multiplier $\mu$ is determined with $g$. We give a direct construction
near $p=0$. Write $g=\sum_n g_n y^n$ and set $g_0=1$.
The first equation gives $g_{n+r}=\mu p^n g_n$. The independent
variables are $g_1,\ldots,g_{r-1},\mu$. At $p=0$ only the
coefficients with $0\le n\le r$ remain, and $g_r=\mu$.
The Jacobian of the $r$ evaluation equations in these variables is
\[
 \big(Q^{jn}-c^jQ^{-jn}\big)_{1\le j,n\le r}.
\]
Factoring $Q^n-cQ^{-n}$ out of column $n$ leaves monic polynomials
of degrees $0,\ldots,r-1$ evaluated at $Q^n+cQ^{-n}$.
The resulting Vandermonde determinant is nonzero at generic
framing and shift. The same determinant with columns
$n=0,\ldots,r-1$ is nonzero, so the initial $\mu$ is nonzero.
The implicit function theorem gives a unique solution near $p=0$.
Indeed the coefficient of $y^{i+lr}$, $0\le i<r$, is
\[
 g_i\mu^l p^{li+rl(l-1)/2},\qquad l\in\mathbb Z.
\]
These series converge normally on compact subsets of
$\mathbb C^\times$ for small $|p|$. Equivalently the construction
works order by order in $p$ over $\mathbb Q(Q,a)$.

To verify \eqref{eq:ers-integer-lame}, apply its left side divided
by $\Theta_p(y)$ to $g$. The relation for $j=1$ removes the pole at
$y=1$, since $\Theta_p(Q^{-r})=-Q^{-r}\Theta_p(Q^r)$.
Its elliptic translates are removable by the multiplier relation,
which the resulting function also satisfies. It retains all the
evaluation relations. Indeed, at $y=Q^{-j}$ inversion exchanges
the two shift coefficients, multiplying their theta ratios by
$Q^r$ and $Q^{-r}$, respectively. The relations at $j-1$ and
$j+1$ then give the relation at $j$ for the output. At $j=1$
the relation at zero is the identity. At $j=r$ the coefficient
of $g(Q^{r+1})$ vanishes, as does its partner at $Q^{-r}$.
For the fixed $\mu$ the space satisfying both conditions has dimension
one. A solution with $g_0=0$ must vanish, by the nonsingular minor on
$n=1,\ldots,r-1$ at $p=0$, which persists near $p=0$.
Thus the operator acts on $g$ by a scalar. Dividing by $B_r$,
expanding in the cyclic chamber and normalizing by the position-constant
term gives the particle branch of the preceding construction.
At $p=0$ its leading coefficient is one and the energy is $s_1+s_2$.

For example, if $r=1$ one has $g(y)\propto\Theta_p(by)$, where
\[
  Qa\,\Theta_p(b/Q)=\Theta_p(Qb),\qquad
  b\big|_{p=0}=\frac{1-aQ}{Q-a}.
\]
This gives the complete particle wave as the position-constant
normalization of $\Theta_p(by)/B_1(y)$. At arbitrary $r$ the
Fourier construction likewise fixes every mode, including the first
few position exponents where formulas for long partition rows need
separate evaluation. For the Laumon sum we first need to make sense of
evaluation at $Q^{\pm j}$ outside its original formal chamber. The
Ext calculation below gives a rational continuation at each winding
and proves all $r$ evaluation identities. The framing exchange and Proposition~\ref{prop:ers-laumon-framing-induction}
then identify the geometric and particle sections, including their
transformation under $y\mapsto py$.

%% file: sections/laumon-integer-geometry.tex
\paragraph{The position coefficients of the Laumon series at positive integer coupling.}
Fix $t=Q^{r+1}$ with $r\ge1$. In winding $k$ the stable
Laumon coefficient, \emph{before} constant-term division and at
generic finite $\kappa$, is a Laurent polynomial in $x=Q^m$ supported
in $[-r,r]$. Here the two cyclic degrees are $(m+k,k)$ and stability
means $m\ge k$. The same assertion holds after constant-term division
and passage to $\kappa=1$. The bound is independent of $k$.

We use the Ext operator of Negu\c{t}
\cite[(2.47), (2.51)--(2.57), Proposition~2.72 and (4.20)]{QEllNegut},
with quantum group parameter $h$ satisfying $h^2=Q$. The torus
convention is important. Invert the geometric equivariant characters in
\cite[Theorem~3.3]{QEllShiraishi}. More explicitly, use $h^2=Q$, $\bar h^2=\kappa^2$, and
$u_i^2=C\kappa^{-i}/s_i$ in Negu\c{t}'s notation, with $C$ any
common scalar. On writing the boxes in row $j$ as a geometric sum
in $Q$, the products of their ext weights from (4.20) are the two
row intervals in \cite[Definition~1.1 and Proposition~3.1]{QEllShiraishi}.
Equivalently, in this convention the tangent weights $w$ on the diagonal are the monomials in the denominator of
Shiraishi's Nekrasov product, since the character map $L$ of his
Section~3.1 inverts these monomials. The horizontal tangent weight
of the one-box partition is $Q^{-1}=h^{-2}$. Set the two framings on
the source and target of the Ext operator equal, and take its mass
index to be $r$. In cyclic degree $\mathbf d$ its diagonal class
contains the scalar $h^{-2r|\mathbf d|}$ from (2.51). Since there
are $2|\mathbf d|$ tangent weights, its fixed-point contribution is
\[
 h^{-2r|\mathbf d|}\prod_w\frac{1-h^{2r}/w}{1-1/w}
 =\beta^{-|\mathbf d|}\prod_w\frac{1-\beta w}{1-w},
 \qquad \beta=Q^{-r}.
\]
Thus the trace of the degree-diagonal block of this operator is
precisely the raw Laumon coefficient in our cyclic variables.

First consider one matrix entry of the operator at unequal degrees.
For each framing let $L_j,M_j$ be the row lengths, starting at $j=0$,
of the target and source, respectively. The Ext bundle is an actual
bundle, and a weight $Q^r$ in it kills this matrix entry. To find
these weights, keep the terms in (4.20) with trivial framing ratio
and trivial power of the second rotation. With
$S_l=1+Q+\cdots+Q^{l-1}$, $S_0=0$, the contribution of this framing is
\begin{align*}
 S_{L_0}+(1-Q^{-1})\sum_{j\ge0} S_{L_j}
       (S_{M_{j-1}}^*-S_{M_j}^*)
 &=\sum_{j\ge0} Q^{-M_j}(S_{L_j}-S_{L_{j+1}}).
\end{align*}
Here $M_{-1}=0$ and the star inverts $Q$. Indeed the box weights
in \cite[(3.52)--(3.53)]{LaumonVerma} pair equal rows in
$V_i/(V'_i)$ and adjacent rows in $V_i/(V'_{i-1})$. The framing
term $V_i/u_i^2$ supplies the initial row. Each interval on the
right contains the powers from $L_{j+1}-M_j$ to $L_j-1-M_j$.
If $L_j>M_j+r$ for any $j$, the last such row gives an interval
containing $r$. The entry can therefore survive only if
$L_j\le M_j+r$ for every row in every framing. At fixed second
cyclic degree $k$, at most $k$ first-color boxes occur below the
unbounded first row of the first partition or in the other
partition, by pairing each such box with a second-color box.
Hence, for each fixed source and fixed target second degree, only
finitely many target first degrees can have nonzero matrix entries.

Write $e_1$ for the simple generator that increases the first cyclic
degree. It acts injectively at generic framing. For example a weight
vector in its kernel would generate a finite-dimensional module for
the horizontal $U_h(\mathfrak{sl}_2)$, since the opposite generator
decreases that degree. Its highest weight would have to be integral,
which the generic framing excludes. At fixed second degree $k$ choose
a complement to the image of $e_1$ in each first degree. Its basis
vectors give strings $v,e_1v,e_1^2v,\ldots$. Only finitely many
strings start, since the number of fixed points is constant for
first degree $m+k\ge2k$ by the partition count above.

On one such string denote by $u_{i,n}$ the coefficient of $e_1^i v$
in the projection of $A_r e_1^n v$ to second degree $k$, in the basis
of all the strings. Only finitely many $u_{i,0}$ are nonzero by the
row bound. Put $[z]=(z-z^{-1})/(h-h^{-1})$. The Cartan weights (2.47)
and the commutator (2.57) give, for a constant $B$ on this string,
\[
 u_{i,n+1}=u_{i-1,n}-[Bh^{i+n}]u_{i,n},\qquad u_{-1,n}=0 .
\]
In fact the first Cartan weight of $e_1^n v$ is $h^n$ times its
value on $v$, and the second weight of $e_1^i v$ is $h^{-i}$ times
its initial value. This also shows that the projected relation
introduces no coefficients from other strings.

For $d\ge0$ the solution has the following closed form, with the
symmetric Gaussian binomial coefficient.
\[
 u_{n+d,n}=\sum_{j=0}^n(-1)^j \genfrac{[}{]}{0pt}{}{n}{j}_h
           \prod_{l=0}^{j-1}[Bh^{n+d+l}]\,u_{d+j,0},
 \qquad
 \genfrac{[}{]}{0pt}{}{n}{j}_h=\prod_{l=0}^{j-1}\frac{[h^{n-l}]}{[h^{j-l}]} .
\]
For induction factor the common $j-1$ brackets from the two terms
of the recurrence. The remaining identity is
\[
 \genfrac{[}{]}{0pt}{}{n+1}{j}_h [Bh^{n+d+j}]
 =\genfrac{[}{]}{0pt}{}{n}{j}_h[Bh^{n+d}]
  +\genfrac{[}{]}{0pt}{}{n}{j-1}_h[Bh^{2n+d+1}],
\]
which follows by comparing the coefficients of $B$ and $B^{-1}$
in the two Gaussian Pascal identities. At $d=0$ the sum can be
extended over the finite support of $u_{j,0}$, since the product for
the binomial coefficient vanishes for $j>n\ge0$. Its product with
the $j$ brackets has even exponents in $h^n$. Thus the diagonal
contribution of the string is a Laurent polynomial in $Q^n$ as
soon as the string starts. At each degree the trace sums this
formula over exactly those strings which have started. In
particular it also gives the boundary coefficients without
continuing a string to negative $n$. In the stable range all
strings are present and $n-m$ is fixed on each string. This proves
Laurent polynomiality in $x=Q^m$. In fact there is a common
involution on these Laurent polynomials. If the string starts in
degree $(b,k)$, (2.47) gives
\[
 B=h^{r+1}(u_1/u_2)Q^{b-k},\qquad
 BQ^n=h^{r+1}(u_1/u_2)x.
\]
The raw horizontal one-box weights $Q^{-1},a/(Q\kappa)$ give
$u_2^2/u_1^2=a/\kappa$ by (4.20). The factors of the Gaussian
coefficient pair with those of the second product since
\[
 (h-h^{-1})^2[h^{n-l}][Bh^{n+l}]
  = BQ^n+B^{-1}Q^{-n}-Bh^{2l}-B^{-1}h^{-2l}.
\]
Each diagonal contribution is consequently a polynomial in
$BQ^n+(BQ^n)^{-1}$ whenever the string is present. The stable sum
is invariant under $x\mapsto a/(\kappa t x)$, independently of
the winding and of the choice of string origins.

To bound its degree, use the fixed-point calculation once more. At
integer coupling the one-row product telescopes at finite rotation,
\[
 c_m(\kappa)=x^r\prod_{j=1}^{r}
 \frac{(1-Q^{-j}/x)(1-aQ^{-j}/(\kappa x))}
      {(1-Q^{-j})(1-aQ^{-j}/\kappa)} .
\]
After removing this product, each stable tail consists of finitely
many integral powers of $(1-\beta z)/(1-z)$ with $z$ a monomial
in $Q,a,\kappa,x$. Terms vanishing identically at the specialization can be omitted.
Every factor with nonzero $x$ exponent has nonzero finite limits
at zero and infinity.
Thus the trace grows at most as $x^{r}$ at infinity and as $x^{-r}$
at zero. These two bounds prove the assertion about its exponents.
Constant-term division only multiplies and adds lower-winding
coefficients with position-independent scalars. Finally interpolate
the normalized stable Laurent polynomial at $2r+1$ distinct
$x=Q^m$ in the stable range. The coefficients at these points are
regular at $\kappa=1$ by Theorem~\ref{thm:ers-laumon-stationary}
also at $\beta=Q^{-r}$. Indeed the diagram denominators
do not involve $\beta$, and the constant term used in the
normalization is a power series with leading term $1$.
Thus coefficientwise regularity at $\kappa=1$ specializes, and
the Laurent coefficients are regular as well. The normalized stationary polynomials inherit
the involution $x\mapsto a/(t x)$.

The involution proves all $r$ evaluation identities in
\eqref{eq:ers-integer-resonance} for the Laumon function. To see
this, write its normalized stable coefficient at winding $k$ as
$\sum_{i=-r}^r A_{k,i}x^i$. Then
$A_{k,-i}=(a/t)^i A_{k,i}$. In the rational function of $y$ at
that winding, the coefficient of $(1-Q^i y)^{-1}$ is $A_{k,i}$,
since removing any finite number of initial Fourier modes changes
only a Laurent polynomial. Thus $B_r(y)f(y,p)$ can be evaluated
at $Q^{\pm j}$ order by order. The quotient of the factors of
$B_r$ left after canceling the simple pole is
\[
 \frac{\prod_{h\ne-j}\Theta_p(Q^{h+j})}
      {\prod_{h\ne j}\Theta_p(Q^{h-j})}=Q^{(2r+1)j},
 \qquad -r\le h\le r .
\]
Here the common factor $\lim_{z\to1}\Theta_p(z)/(1-z)$ cancels,
and theta inversion proves the displayed identity. Combining it
with the relation between $A_{k,-j}$ and $A_{k,j}$ gives
$g(Q^j)=(aQ^r)^j g(Q^{-j})$ for $1\le j\le r$. Finite
boundary corrections do not affect this argument. This proves
the evaluation part of the elliptic construction in every winding.

\paragraph{Exchanging the framings in a stable Laumon coefficient.}
There is a second symmetry which holds for generic $\beta=Q/t$,
before taking the stationary limit. Divide each fixed-point
contribution to the raw stable coefficient by its one-row weight
$c_m(\kappa)$ and write $H_k(x;a,\kappa,\beta)$ for the sum
of these quotients. We claim
\begin{equation}\label{eq:ers-laumon-pure-framing}
 H_k(x;a,\kappa,\beta)
   =H_k(\kappa x/a;\kappa^2/a,\kappa,\beta).
\end{equation}
This identity preserves the individual fixed-point contributions
after a permutation of the stable shapes.

To see this, write a stable pair as $((L,A),B)$, where $L$ is
the long row and $A,B$ are the two remaining partitions. Index
their rows starting at zero and pad them with zeros. Then
\[
 k=\sum_{i\ge0}(A_{2i}+B_{2i}),\qquad
 L=m+j,\qquad j=k-\sum_{i\ge0}(A_{2i+1}+B_{2i+1}).
\]
In particular $j$ and $k$ are unchanged by exchanging $A,B$.
Put $U=u_1^2$, $V=u_2^2$, so that $V/U=a/\kappa$, and put
$R=\bar h^2=\kappa^2$. The two tautological characters in
\cite[(3.52)--(3.53)]{LaumonVerma} are
\begin{align*}
 S=V_2&=\sum_{i\ge0}R^i\big(U S_{A_{2i}}+V S_{B_{2i}}\big),\\
 W=V_1&=U S_L+\sum_{i\ge0}R^{i+1}
                \big(U S_{A_{2i+1}}+V S_{B_{2i+1}}\big).
\end{align*}
As before $S_n=(1-Q^n)/(1-Q)$. Read $Q^L=Q^jx$ throughout.
Simultaneously exchange $A,B$ and $U,V$, and replace $x$ by
$Ux/V$. The character $S$ stays fixed and $W$ becomes $W+\Delta$,
where
\[
 \Delta=\frac{V-U}{1-Q}.
\]
Indeed the two bounded sums are unchanged, and the transformed
long row has $VQ^{L'}=UQ^L$. This is an identity of rational
characters. It does not require $L'$ to be an integer for a
generic choice of framings.

Write $J=1-Q^{-1}$, $\alpha=R^{-1}$, and take the star to
invert the torus variables and $x$. By periodicity,
$V_0^*=\alpha S^*$ and $u_3^2=\alpha U$. On the diagonal
\cite[(4.20)]{QEllNegut} becomes
\[
 T(W,S;U,V)
 =J(\alpha WS^*-WW^*+SW^*-SS^*)
     +\frac{V}{Q}W^*+\frac{W}{U}
     +\frac{\alpha U}{Q}S^*+\frac{S}{V}.
\]
In $T(W+\Delta,S;V,U)-T(W,S;U,V)$ the coefficient of $W$
is $-J\Delta^*+V^{-1}-U^{-1}$ and that of $S$ is its
negative. The coefficient of $W^*$ is $-J\Delta+(U-V)/Q$
and that of $S^*$ is $-\alpha$ times this expression. All four
vanish. The difference is therefore independent of $W,S$.

For the reference one-row partition $W_0=U(1-x)/(1-Q)$ and
$S=0$. It transforms by exactly the same addition $\Delta$.
It follows that
\[
 T(W,S;U,V)-T(W_0,0;U,V)
\]
is invariant under the exchange. This relative character is a
finite Laurent polynomial in the torus variables and $x$.
Indeed $S_L-S_m=x(1-Q^j)/(1-Q)$ is a finite sum, so $W-W_0$
and $S$ are finite. The remaining cross terms use $JW_0$ or
$JW_0^*$, in which the denominators cancel.
Thus the equality of characters implies equality of the relative
Euler products, by sending each weight $w$ to
$(1-\beta w)/(1-w)$ multiplicatively, including weights with
negative multiplicity. The common degree factor is $\beta^{-2k}$.
Exchanging the two tails is a bijection on stable shapes, which
proves \eqref{eq:ers-laumon-pure-framing}.

Return to $\beta=Q^{-r}$. The one-row coefficient has the same
involution as the full stable coefficient. Their quotient therefore
satisfies $H_k(x;a,\kappa,\beta)=
H_k(a/(\kappa t x);a,\kappa,\beta)$.
Applying this involution on the right of
\eqref{eq:ers-laumon-pure-framing} gives
\[
 H_k(x;a,\kappa,\beta)=
 H_k\!\left(\frac{\beta}{Qx};\frac{\kappa^2}{a},
                            \kappa,\beta\right).
\]
In fact this last rational identity also extends to generic $\beta$
by interpolation over all $r\ge1$. Only the integer specializations
are needed below.

For clarity let $F_a(y,p;\kappa)$ denote the \emph{raw} series
at integer coupling. At fixed winding it defines a rational function
of $y$, since its infinite positive tail has denominator dividing
$\prod_{i=-r}^r(1-Q^iy)$ and the other terms are a Laurent
polynomial. The reflection in these rational functions is
\begin{equation}\label{eq:ers-laumon-integer-horizontal}
 F_a(1/y,p;\kappa)
   =-c_{-r-1}(\kappa)\,y^{r+1}F_{\kappa^2/a}(y,p;\kappa).
\end{equation}
Here $c_{-r-1}(\kappa)$ is the one-row Laurent polynomial in $x$
evaluated at $Q^{-r-1}$ with framing $a$. Its product formula gives
\[
 c(Q^{-r-1}/x;a,\kappa)
     =c_{-r-1}(\kappa)\,c(x;\kappa^2/a,\kappa),
\]
as can also be seen by comparing the roots and setting $x=1$.
Multiplying the reflected $H_k$ by this formula proves the stable
coefficient identity in \eqref{eq:ers-laumon-integer-horizontal}
at every winding. The minus sign comes from expanding
$(1-Q^i/y)^{-1}$ at $y=0$. The boundary calculation below extends
the equality to the full rational functions through winding $k$
whenever $r\ge2k$. This range already suffices for interpolation.
For small fixed $r$, the stability calculation on its own
does not compare the finitely many boundary coefficients of
\eqref{eq:ers-laumon-integer-horizontal} at all windings.

%% file: sections/laumon-integer-boundary.tex
\paragraph{Continuation to the boundary of the two-particle chamber.}
\begin{proposition}\label{prop:ers-laumon-integer-strip}
Assume that the two-particle Laumon wave agrees with the particle
wave through $p^{k-1}$ at generic coupling. To prove agreement at
$p^k$ it suffices to prove it at $1\le m\le k-1$ at generic coupling.
The same conclusion follows if these coefficients agree at infinitely
many $t=Q^{r+1}$ with $r\ge k$ and $Q,a$ generic.
\end{proposition}
To prove the proposition we continue the long-row formula at integer
coupling. At winding $k$ the stable
Laurent polynomial gives the actual Laumon coefficient for
$m\ge k-r$, including negative $m$ when $r>k$. A coefficient
with negative first cyclic degree is understood to vanish. This holds
before the stationary limit. At the next exponent $m=k-r-1$ there is exactly
one correction. It agrees with the correction on the particle side
at every such $k$.

To see this, keep the two partitions except for the length $L=m+j$
of the first row and sum over the stable list of tails, $0\le j\le k$.
Write $b$ for the length of the row below it, so $b\le k$. For a
signed length use
\[
 H_A(d,n)=\prod_{i=d}^{d+n-1}h(AQ^i),\qquad
 H_A(d,-n)=1/H_A(d-n,n)\quad(n>0),
 \qquad h(v)=\frac{1-Q^{-r}v}{1-v}.
\]
At a removable common zero all binomials are canceled first.
For a varying interval of nonnegative length $n$, telescoping leaves
just $r$ factors at each end. This continues each stable term
rationally in $Q^m$. At generic $a,\kappa$ the only factor for which
an inadmissible first row can produce a singular unshifted self weight
is the first self product with both indices in the top row. All other
varying factors have a nontrivial framing or rotation character.
The top self product has the polynomial continuation
\[
 \prod_{j'=1}^{L-b}h(Q^{-j'})
   =\prod_{i=1}^r\frac{1-Q^{-(L-b)-i}}{1-Q^{-i}} .
\]
Thus an inadmissible tail with $1\le b-L\le r$ contributes zero.
If $m\ge k-r$, these exhaust the inadmissible tails, including a
negative first row. A zero first row is admissible only for an empty
first partition. The raw sum
therefore agrees with its stable expression throughout the stated
range. The same argument applies at all lower windings in the
constant-term division. The Laurent polynomiality and coefficientwise
regularity proved above let us then specialize $\kappa=1$.

At $m=k-r-1$ the only additional tail has $L=m$, $b=k$.
All second-color boxes are in that row and the other $k$ first-color
boxes must lie in the row below it. Thus the continued shape is
$((m,k,k),\varnothing)$, with its formal first row retained even when
$m\le0$. Its contribution must be subtracted. No lower winding
requires such a subtraction at this $m$. At $\kappa=1$ the amount is
\begin{equation}\label{eq:ers-integer-first-boundary}
 \frac{Q^{-r(r+1)} c_k(a)}{H_1(0,r+1)H_a(0,r+1)} .
\end{equation}
For example $H_1(0,r+1)=\prod_{i=1}^r(1-Q^{-i})/(1-Q^i)$
after cancellation. To verify the formula, the continued shape has
box scalar $\beta^{-m-2k}$ and the following factors at finite
rotation:
\begin{align*}
 &\frac{H_1(-k,k)}{H_1(0,r+1)}\,
 H_{\kappa^2}(-m,k) H_{\kappa^{-2}}(0,k)\\
 &\hspace{9mm}{}\times H_{\kappa/a}(0,k)
 H_{a/\kappa^3}(-k,k) H_{a/\kappa}(-m,m).
\end{align*}
They follow by inserting the three rows in the two Nekrasov products.
The middle self pair multiplies to $\beta^k$ since
$h(v)h(Q^r/v)=\beta$. In the limit the same pairing gives
$H_{1/a}(0,k)H_a(-m,m)H_a(0,r+1)=\beta^k$.
Using $c_k(a)=\beta^{-k}H_1(-k,k)H_a(-k,k)$ proves
\eqref{eq:ers-integer-first-boundary}.

One can check this correction on the particle side without evaluating
any instanton sum. Extend $c_n(A)$ as the Laurent polynomial in $Q^n$
given by the one-row formula at $\kappa=1$. This continuation vanishes
at $n=-1,\ldots,-r$, whereas a negative subscript in an actual
Macdonald wave always gives zero. At $m=k-r-1$ the only discrepant
term in the undivided coefficient of
\eqref{eq:ers-laumon-pieri-target} is therefore
$v_{k,-k}(a)c_{-r-1}(aQ^{-2k})$, with the latter factor continued.

For completeness the extreme Macdonald coefficient is
\[
 v_{k,-k}(a)=c_k(a)\prod_{j=0}^{2k-1}B(aQ^{-j}),
 \qquad B(z)=\frac{(tz-Q)(z-t)}{t(z-Q)(z-1)} .
\]
Here $B(z)=1+c_1(z)-c_1(Qz)$ is the coefficient of the lower
Pieri step and $B(z)=B(Q/z)$. In the Macdonald basis one can exchange
$a$ with $a^{-1}$ and the index $j$ of $\phi_{u+j}$ with $-j$.
The change of basis sends the vector of index $j$ in the second
framing to $b_j$ times the vector of index $-j$ in the first, where
$b_0=1$ and $b_{j+1}=b_j B(aQ^{-j})$. The identity for $B$ makes
multiplication by $z+z^{-1}$ commute with this change. The diagonal
trigonometric energies, in units of $s_2$, change by the common factor
$a$, so the same holds for every $L_n$ by the two recursions above.
The resulting elliptic eigenvectors can differ by a scalar series
with constant one. Lower winding has no component at displacement
$2k$, so the extreme coefficient is unaffected. Finally
$v_{k,k}(a^{-1})=c_k(a)$ by the negative boundary $m=-k$ and color
exchange on the particle branch. This proves the formula.

Using $t=Q^{r+1}$ in $B$ gives
\[
 \prod_{j=0}^{2k-1}B(aQ^{-j})
 =\frac{H_a(-2k,2k)}{H_a(1-2k+r,2k)},\qquad
 c_{-r-1}(aQ^{-2k})=
 \frac{Q^{-r(r+1)}}{H_1(0,r+1)H_a(-2k,r+1)}.
\]
The remaining intervals cancel to give
\eqref{eq:ers-integer-first-boundary}. For negative $m$ the same computation uses signed intervals for the
mixed top-row factor. The two self intervals with opposite rotation
powers must be paired before taking the limit. Deeper boundary
coefficients can have several inadmissible tails.

This reduces the generic induction to a finite set of positive modes
which does not grow with the integer coupling. Suppose the wave is
known through $p^{k-1}$, and take any $r\ge k$. The two stable
polynomials are invariant under $x\mapsto a/(tx)$.
For the particle polynomial this follows term by term from the
one-row formula with $x$ replaced by $Q^l x$ and $a$ by $Q^{2l}a$.
Thus each is a polynomial of degree at most $r$ in
$x+a/(tx)$. Their values already agree at
\[
             m=k-r-1,\ k-r,\ldots,-1,0 .
\]
For $m<0$ use color exchange and lower winding, with zero outside
the chamber. At the leftmost exponent use also
\eqref{eq:ers-integer-first-boundary}. At $m=0$ use the identical
constant-term normalization. This gives $r-k+2$ distinct interpolation
values at generic framing. It suffices to compare
\begin{equation}\label{eq:ers-laumon-interior-strip}
              f_{k,m}\quad\text{for}\quad 1\le m\le k-1
\end{equation}
with their particle coefficients. Once these agree, the $r+1$ values
determine the stable polynomial. All positive modes are then covered
by the continuation above. If \eqref{eq:ers-laumon-interior-strip}
holds generically at a given $k$, the argument applies to every
$r\ge k$, an infinite set of couplings. Interpolation of each
unscaled cyclic coefficient gives the wave identity at generic $t$,
hence at every regular integer coupling, including $r<k$.
At $k=1$ the list is empty. The framing exchange below gives a
uniform proof for the whole list.

The number of remaining conditions can also be seen by counting
polynomials. Write $z=x+a/(tx)$ in this paragraph. At fixed $r\ge k$
the difference of the two stable polynomials must be divisible by
\[
 \prod_{m=k-r-1}^{0}
     \left(z-Q^m-\frac{a}{tQ^m}\right).
\]
The quotient has degree at most $k-2$. When $k\ge2$ this leaves
$k-1$ scalar coefficients at this stage of the argument. Thus the
proved boundary values and the involution alone do not force the
positive-mode identity. For instance the finite list has five
coefficients at $k=6$. The additional relation that fixes this
quotient in every winding is the framing exchange.

\paragraph{Induction by exchange of the two framings.}
We now prove the wave identity without computing the individual
exponents in \eqref{eq:ers-laumon-interior-strip}.
\begin{proposition}\label{prop:ers-laumon-framing-induction}
The termwise exchange of framings \eqref{eq:ers-laumon-pure-framing}
implies the stationary wave equation at every winding for two
particles, including all boundary modes.
\end{proposition}
\begin{proof}
Fix a winding $k$. For every $0\le h\le k$, combining
\eqref{eq:ers-laumon-pure-framing} with the involution of the Ext
trace in the second framing gives the stable reflection with
argument $\beta/(Qx)$ at $\beta=Q^{-r}$.
Fix $r\ge2k$ for the rest of the integer-coupling argument and let
$P_{h,a}(x)$ be the raw stable coefficient before one-row division.
The continuation proved above applies throughout $m\ge-h$, and
$P_{h,a}(Q^m)=0$ also for $h-r\le m<-h$. Thus expanding the
rational coefficient at the other end of the cylinder gives
\[
 [p^h]F_a(1/y,p;\kappa)
   =-\sum_{n\ge h+1}P_{h,a}(Q^{-n})y^n .
\]
The terms with $h+1\le n\le r-h$ vanish. At $n\ge r+1-h$ the
stable reflection, with the one-row factor restored, gives
$c_{-r-1}(\kappa)P_{h,\kappa^2/a}(Q^{n-r-1})$ in place of
$P_{h,a}(Q^{-n})$. The series on the right now starts precisely
at the first actual mode of the other framing. This proves the
full raw reflection \eqref{eq:ers-laumon-integer-horizontal}
through $p^k$. Divide in each original chamber by its own
position-constant term. The quotient of these two scalar series,
including the one-row factor, is regular at $\kappa=1$ after
truncation. Indeed, evaluate the two normalized rational functions
at a single generic $y$ where their initial terms are nonzero. Their
coefficients are regular by stable Laurent interpolation, including
along $a'=\kappa^2/a$, and their quotient recovers the scalar up to
an invertible monomial in $y$. Its constant coefficient is nonzero.
Thus the stationary reflection holds through the same winding, up
to an invertible scalar series. Since $B_r(1/y)=-y^{-(2r+1)}B_r(y)$,
this reflection sends $g_a(y)$ to $y^r g_a(1/y)$ in the other
framing.

We finish by induction on the winding, starting with the one-row
trigonometric solution. Both normalized waves obey
$f_a(p/y,p)=f_{1/a}(y,p)$. On the geometric side this exchanges the
partition colors. On the particle side $\Theta_p(p/z)=\Theta_p(z)$
exchanges the shift terms, and the normalized cyclic solution is
unique. Indeed for a nonconstant relative mode $m$ the diagonal
coefficient in increasing total cyclic degree is
$aQ^{-m}+Q^m-a-1$. On the diagonal $m=0$ the energy is determined
instead. Under cyclic exchange a coefficient at $(k,m)$ with $m<0$
comes from winding $k+m<k$. Write $G_a(y)$ for the
coefficient of $p^k$ in the geometric $g$ minus the particle $g$,
assuming equality in the lower degrees. It is a Laurent polynomial
by pole cancellation. Its negative powers vanish by cyclic exchange
and lower-degree agreement of the two waves. Its constant term is
zero as well. By the common normalization the difference of the two
stripped waves has zero position-constant term. At the first discrepancy only
$B_r(y)|_{p=0}$ multiplies the difference, and this is a polynomial
with constant term one. These arguments apply also to $G_{1/a}$.
The particle has its own reflection, since $y^r g_a(1/y)$ has the
evaluation relations in the other framing and is a degree-$r$ theta
section there. Its constant coefficient at $p=0$ is nonzero, so
uniqueness in \eqref{eq:ers-integer-resonance} identifies that
branch. On subtracting the normalized reflections, their scalar
factors agree in lower degrees. Hence $y^r G_a(1/y)$ is a linear
combination of $G_{1/a}(y)$ and the initial particle polynomial
$[p^0]g_{1/a}(y)$. Both are polynomials. It follows that $G_a$ has
degree at most $r$. The $r$ evaluation relations for $G_a$, together
with $G_a(0)=0$, now give exactly the invertible Vandermonde system
on the coefficients of $y,\ldots,y^r$ used in
\eqref{eq:ers-integer-resonance}. Thus $G_a=0$.

This holds at every $r\ge2k$. Each unscaled chamber coefficient is
Laurent polynomial in $\beta$ on the geometric side and rational in
$\beta$ on the particle side. Equality at these infinitely many
couplings proves equality at generic coupling and at every regular
integer specialization. Indeed the nonconstant cyclic coefficient at
relative position $m\ne0$ is determined on the particle side by
division by $aQ^{-m}+Q^m-a-1$. This is nonzero at generic $Q,a$
and independent of $t$. At relative position zero the normalization
fixes the wave coefficient and the equation determines the energy.
\end{proof}
This proves the wave assertion of Theorem~\ref{thm:ers-laumon-rank-two}.
It also identifies the integer-coupling multiplier of the normalized
Laumon section with the one determined in \eqref{eq:ers-integer-resonance}.
Related wall-crossing formulas for the affine Laumon space compare
stability conditions \cite[Section~4]{LaumonWall}. The exchange used
here follows directly from the relative tangent character of each
pair of partition tails. The proof does not identify the individual
Wilson-loop insertions.

%% file: sections/laumon-rank-two-fifth-winding.tex
At winding five, \eqref{eq:ers-laumon-interior-strip} leaves the
four positive modes $m=1,2,3,4$. Adding $3/4$ and its reciprocal to
\eqref{eq:ers-quartic-grid} gives $29$ distinct couplings for residuals
of degree at most $28$ after clearing a Laurent monomial. For these four modes the ancillary calculation evaluates
$17$ couplings directly and obtains the other $12$ by the same
involution. This checks the fifth winding independently of the
induction in the framing variables.

%% file: sections/laumon-integer-support.tex
\paragraph{The opposite integer specialization and its boundary coefficients.}
The alternative sequence $t=Q^{-r}$, $r\ge1$, gives direct information
on the Laumon coefficients at arbitrarily large winding. Mironov,
Morozov, Popolitov and Zakirova describe the polynomial reduction
at each level and its finite-root evaluation relations in
\cite[(23)--(25)]{DELLTriads}. They point out that these evaluations
leave positive levels undetermined. We give the exact support
boundary and its stationary coefficients in two particles. Here
$\beta=Q^{r+1}$, and the ungauged equation for $f$ is already
\eqref{eq:ers-integer-lame}. In the fixed-point sum each row drop $d$,
which is the multiplicity of a column height, contributes the self factors
$h(Q^{-s})$ for $1\le s\le d$ from equal row indices in the first
product. Hence $d>r$ gives zero even before the stationary limit.

For a pair of partitions with all drops at most $r$, record the
multiplicity of height $2j+1$ in the first partition by $N_j$ and
the multiplicity of the same height in the second by $r-N_{-j-1}$
for $j\ge0$. Thus $0\le N_j\le r$. Subtract the sequence with
$N_j=r$ for $j<0$ and $N_j=0$ for $j\ge0$, and denote the
difference by $\delta N_j$. An odd column in the first partition
contributes $+1$ to its position exponent, and one in the second
contributes $-1$. Their total position exponent and winding are
\[
 m=\sum_{j\in\mathbb Z}\delta N_j,\qquad
 k_{\rm odd}=\sum_{j\in\mathbb Z}j\,\delta N_j.
\]
Even columns add only nonnegative winding. Translating $N_j$ to
$N_{j-1}$, keeping the even columns fixed, gives a bijection on the
admissible shapes under $(m,k)\mapsto(m+r,k+m)$.
For $m=i+lr$, $0\le i<r$, the minimum possible winding is therefore
\[
 k_{\min}(m)=li+rl(l-1)/2.
\]
Indeed for $0\le i<r$ its minimum is zero and is achieved only by
the one-row pair $((i),\varnothing)$. This proves that at each winding
the specialized Laumon wave has finite Laurent support in $y$,
including after constant-term division. This bound agrees with the
Fourier support of a degree-$r$ theta section.

We can compute its coefficient at this boundary in every winding.
Writing $c_i(a)$ for the one-row coefficient specialized to
$\beta=Q^{r+1}$, the result is
\begin{equation}\label{eq:ers-laumon-integer-edge}
 f_{k_{\min}(m),m}=c_i(a)c_r(a)^l,\qquad m=i+lr,\qquad l\in\mathbb Z .
\end{equation}
For $m\ge0$ the unique minimizing shape is $(\lambda_m,\varnothing)$.
Its first row has length $m$, followed by two rows of each positive
length $m-r,m-2r,\ldots$. Thus $\lambda_{m+r}$ prepends the two rows
$m+r,m$ to $\lambda_m$, including the case $m=0$ with a zero row omitted.
The constant-term division cannot change its coefficient since lower
winding at the same $m$ is absent.

For details of the comparison of weights let $L_j=m-rj$ run over its
positive lengths and put $d_j=\min(r,L_j)$. The drop $d_j$ is at
row $2j$ in zero-based indexing. On inserting the two rows the ratio
of the first-color self factors is
\begin{align*}
 &\prod_{s=1}^r h(Q^{-s})\!
 \prod_{j:L_j>0}\prod_{v=0}^{d_j-1}
 h(Q^{-r(j+1)-d_j+v}\kappa^{2(j+1)})
 h(Q^{rj+v}\kappa^{-2(j+1)})
   =\beta^m\prod_{s=1}^r h(Q^{-s}).
\end{align*}
Indeed for the old drop $d_j$ the partners in the first self product
have even indices $0,2,\ldots,2j$, and those in the second have odd
indices $1,3,\ldots,2j-1$. Moving this drop to $2j+2$ adds precisely
the end partners shown. Pair $v$ in the first factor with $d_j-1-v$
in the second and use $h(v)h(1/(\beta v))=\beta$.
For the mixed products the new and old factors have a regular nonzero
ratio at generic framing. At $\kappa=1$ this ratio is
\[
 \prod_{s=1}^{m+r}h(aQ^{-s})\prod_{s=0}^{m-1}h(a^{-1}Q^s)
       =\beta^m\prod_{s=1}^r h(aQ^{-s}).
\]
In fact the new top drop gives the arguments $aQ^{-s}$ for
$m+1\le s\le m+r$. Each old drop adds one mixed partner of each
orientation, with exponents $-L_j+v$ and $L_j-d_j+v$,
$0\le v<d_j$. The $2m+r$ additional boxes carry the factor
$\beta^{-2m-r}$. Combining these three results gives precisely
$c_r(a)$ per translation and proves \eqref{eq:ers-laumon-integer-edge}
for $m\ge0$. Exchanging the two colors gives the negative exponents,
since the same elementary pairing gives
$c_{r-i}(a^{-1})=c_i(a)/c_r(a)$.

This matches the leading coefficient of every Fourier mode of the
particle theta section in \eqref{eq:ers-integer-resonance}:
at $p=0$ its coefficients are $c_0,\ldots,c_r$ with $\mu(0)=c_r$.
On the interior the shape bijection alone does not transport the
weights by a common factor. For example, at $r=1$ the pair $((1),(1))$
maps to $((1,1,1),\varnothing)$. The former weight is regular and the
latter has a pole at $\kappa=1$ at generic framing. The pair
$((1,1),\varnothing)$ maps to $((2,1),\varnothing)$, changing a
singular weight into a regular one. Therefore an extension from the
boundary would require cancellation between different fixed points.
Even on this sequence interpolation is legitimate for each fixed
$(k,m)$ using the unscaled Laurent-polynomial bound. The long one-row
factor used for the stable range vanishes on this specialization and
must not be divided out there.

\paragraph{Finite-root evaluations from the Ext commutator.}
The evaluations at the untranslated root of the opposite grid can
also be proved in the affine Laumon module. Use the torus convention
of the Ext calculation above, with $h^2=Q$. To specialize to $t=Q^{-r}$
take Negu\c{t}'s mass index $-r-1$. For a fixed second cyclic degree
$k$ and $0\le d\le r$ form the weighted diagonal trace
\[
 C_d(z)=\sum_{n\ge0} z^{n-k}
 \operatorname{Tr}_{(n,k)}(e_1^d A_{-r-1}).
\]
The trace here means the projection back to $(n,k)$ before taking
the trace. In particular $C_0$ is the raw winding-$k$ polynomial.
Each $C_d$ is a Laurent polynomial, also at finite $\kappa$.
Indeed, in a diagonal term the sequence of $d$ elementary Hecke
modifications after the Ext matrix entry adds precisely $d$ boxes.
If $M,L$ denote the first diagrams before and after the Ext entry,
respectively, then $L\subseteq M$ and $0\le M_0-L_0\le d$,
using zero-based row indices. This follows from the flag inclusion
in the Hecke correspondence, which is inclusion of the associated
monomial ideals on fixed points. For $n$ large at fixed $k$ one has
$M_0\ge n-k$ and $L_1\le k$. The exponent interval
$[L_1-M_0,L_0-1-M_0]$ in the Ext bundle therefore contains
$-r-1$. Its Euler factor at this mass vanishes. Hence the diagonal
trace has finite support in $n$.

Put $\zeta=h^{-r}u_1/u_2$ and $c_d=Q^d\zeta^{-2}$.
Multiplying the simple-root commutator
\cite[(2.57)]{QEllNegut} on the left by $e_1^d$ and taking these
traces gives, for $d<r$,
\[
 (1-z^{-1})(h-h^{-1}) C_{d+1}(z)
     = h^{-d}\zeta\,C_d(Qz)-h^d\zeta^{-1}C_d(z/Q).
\]
The $z^{-1}$ arises by cycling one $e_1$ to the left.
In the Cartan term the intermediate first degree is $n-d$, giving
the factor $h^{-d}$. All reindexings involve finite traces.
At $z=1$ this implies $C_d(Q)=c_d C_d(Q^{-1})$ for $d<r$.
More generally compare the recurrence at $z=Q^j$ and $Q^{-j}$.
Since $c_{d+1}=Qc_d$, the evaluation at $j$ for $C_{d+1}$
and the one at $j-1$ for $C_d$ imply the one at $j+1$ for $C_d$.
Starting with $j=1$ gives
\[
 C_0(Q^j)=\big(aQ^r/\kappa\big)^j C_0(Q^{-j}),
 \qquad 1\le j\le r .
\]
These identities hold in every winding before constant-term
division. The scalar division preserves them. The finite Laurent
support established above allows passage to the stationary limit,
giving the second equation of \eqref{eq:ers-integer-resonance} for
the ungauged Laumon wave on the opposite grid.

\paragraph{A sufficient family of evaluation identities.}
The parabolic support bound gives a way of reconstructing the
opposite-grid wave without assuming a theta transformation law for it.
For a formal series $f$ with that support, suppose that
\begin{equation}\label{eq:ers-all-affine-evaluations}
 f(p^hQ^j)=\big(aQ^{r-2rh}\big)^j f(p^hQ^{-j})
 \qquad (h\in\mathbb Z,\ 1\le j\le r).
\end{equation}
Both sides are well-defined Laurent series in $p$. The contributions
to a fixed coefficient have $k+hm$ fixed and
$k\ge k_{\min}(m)$, which allows only finitely many $m$.
The particle theta section satisfies all these identities by
\eqref{eq:ers-integer-resonance}.

In fact \eqref{eq:ers-all-affine-evaluations} and the normalization
$f_{k,0}=\delta_{k,0}$ determine every coefficient.
Compare two such series and induct on $d=k-k_{\min}(m)$.
For any $h$, the minimum of $k_{\min}(m)+hm$ is achieved on the $r+1$
consecutive integers from $m_0=-hr$ to $m_0+r$. Take the coefficient
of $p^{d+\min_m(k_{\min}(m)+hm)}$ in \eqref{eq:ers-all-affine-evaluations}.
All terms outside that interval agree by induction, since their
depth is strictly smaller. For the differences at the $r+1$ positions
of the interval the $r$ homogeneous equations have columns proportional,
by row scaling independent of the column, to
\[
 \big(Q^{jn}-c^jQ^{-jn}\big)_{1\le j\le r},
 \qquad m=m_0+n,\quad 0\le n\le r,\quad c=aQ^r .
\]
Indeed $aQ^{r-2rh}=cQ^{2m_0}$. Omitting either endpoint leaves an
invertible Vandermonde matrix as above. At $m=0$ the difference
vanishes by normalization. Propagate first through the intervals on
either side of zero and then through all their neighbors, using the
shared endpoint at each step. This proves equality at depth $d$ and
completes the induction.

Formula \eqref{eq:ers-all-affine-evaluations} is thus a sufficient
geometric target, including all boundary modes. The finite-root
relations at $h=0$ and their color exchange at $h=1$ leave the other
intervals to be determined. We have not derived the family at general
$h$ from the fixed-point formula.
There is evidence for the stronger version at finite rotation:
in the unnormalized sum replace $aQ^{r-2rh}$ by
$(aQ^r/\kappa)(\kappa Q^{-r})^{2h}$. At $Q=2/3$, $a=7/5$,
$\kappa=5/4$ the ancillary calculation verifies this directly from
the diagram weights for $r=1,2$, $-2\le h\le3$, and the first four
powers after shifting the lowest power of $p$ to zero. The charge
translation above enumerates every contributing shape in these
finite tests. We do not assume a reflection identity for individual
fixed-point contributions.

%% file: sections/laumon-rank-three-checks.tex
\paragraph{Two independent position variables in three particles.}
Set $y_i=X_{i+1}/X_i$ for $i=1,2$ and $y_3=pX_1/X_3$.
The coefficient of $p\,y_1^u y_2^v$ has cyclic degree $(u+1,v+1,1)$.
For instance, on the ray $(M,1,1)$ remove the top row of the first
partition. Each remaining box of color one has a box of color three
immediately above it, so at most one such box remains. Dividing by
the single-row weight leaves finitely many tails, each rational in
$Q^M$ for large $M$. After subtracting the balanced term at finite
rotation one may take the stationary limit. This checks both
noncentral equations along the whole ray, with the short rows
evaluated at their actual lengths. The ancillary calculations also
treat the rays $(M,2,1)$ and $(M,1,2)$. Their cyclic rotations
follow by relabeling the degrees and framings together.
The next argument treats arbitrary transverse degrees.

%% file: sections/laumon-higher-rank-framings.tex
\paragraph{A simple-root calculation in higher rank.}
Use the cyclic coordinates $y_i$ of Section~\ref{sec:oval3}, with
$p=\prod_jy_j$. Fix $i$ and all $d_j$ for $j\ne i$. Write
\[
 n=d_i,\qquad Y=y_i,\qquad x=Q^n,\qquad
 D=d_{i-1}+d_{i+1},\qquad a_i=s_i/s_{i+1}.
\]
Indices are cyclic. For $N=2$ the neighbor is counted twice. For
$N=3$, for example, in the $y_1$ direction $D=d_2+d_3$.
Let $F_{s,\widehat d}(Y;\kappa)$ be the coefficient of
$\prod_{j\ne i}y_j^{d_j}$ in the raw Laumon series with argument
$\beta=Q/t$. The ordering can be rotated so that $i<N$.
The two equivariant framings\phantomsection\label{page:laumon-adjacent-color-characters} in this calculation are $U=u_i^2$
and $V=u_{i+1}^2$, with $u_j^2=C\kappa^{-j}/s_j$,
$h^2=Q$, $\bar h^2=\kappa^N$, and $V/U=a_i/\kappa$.

Remove the top row of the partition of framing $i$. All $i$-colored
boxes outside this row can be paired injectively with boxes immediately
above them, of color $i-1$. If there are $e$ such boxes, the top row
has length $L=n-e$, where $e\le d_{i-1}$. The length $b$ of the row
immediately below it is at most $d_{i+1}$. The choices of the remaining
rows are finite and independent of $n$ as soon as $n\ge D$, since
$L\ge b$ in this range. This includes arbitrary fixed degrees in the
other $N-3$ directions.

Divide each stable fixed-point contribution by the one-row weight and denote the
sum of these quotients by $H_{i,\widehat d}(x;s,\kappa,\beta)$. To exchange $U,V$,
exchange the tail below the removed row with the entire partition
of framing $i+1$. Their initial colors agree. In
\cite[(3.52)--(3.53)]{LaumonVerma} the corresponding boxes have
the same second rotation power, since the change of framing index
compensates the change of row index. Thus the bounded parts of
\emph{all} tautological characters are unchanged. Replace
$x$ by $Ux/V$. The unbounded row has $UQ^L=VQ^{L'}$, and only
$V_i$ changes, by $(V-U)/(1-Q)$. Write this difference as $\Delta_i$.
In the diagonal Ext character \cite[(4.20)]{QEllNegut}, only the
terms involving $V_i,V_{i-1},V_{i+1}$ and their duals need checking.
The coefficient of $V_i$ in the difference is
$-(1-Q^{-1})\Delta_i^*+V^{-1}-U^{-1}$, and the coefficient
of $V_{i+1}$ is its negative.
The coefficients of $V_i^*$ and $V_{i-1}^*$ are
$-(1-Q^{-1})\Delta_i+(U-V)/Q$ and its negative.
All four vanish. The same computation at the cyclic cut uses the
periodic extension $V_{j+N}=\kappa^{-N}V_j$ and
$u_{j+N}^2=\kappa^{-N}u_j^2$, or equivalently a rotation.
Subtracting the reference one-row character cancels the remaining
constant, exactly as in \eqref{eq:ers-laumon-pure-framing}.
The relative character is a finite Laurent polynomial in $x$,
since $S_{n-e}-S_n$ is a finite signed interval. Consequently the
exchange preserves each relative Euler product for generic $\beta$,
and
\begin{equation}\label{eq:ers-higher-stable-exchange}
 H_{i,\widehat d}(x;s,\kappa,\beta)
    =H_{i,\widehat d}\bigl(\kappa x/a_i;s',\kappa,\beta\bigr),
 \qquad (s'_i,s'_{i+1})=(\kappa s_{i+1},s_i/\kappa).
\end{equation}
All other framings and the transverse degrees stay fixed.

At $t=Q^{r+1}$ denote the full stable coefficient, with its one-row
factor restored, by $P_{i,\widehat d,s}(x)$. It is a Laurent
polynomial of degrees $-r,\ldots,r$ satisfying
\begin{equation}\label{eq:ers-higher-trace-involution}
 P_{i,\widehat d,s}(x)
   =P_{i,\widehat d,s}\bigl((V/U)Q^{D-r-1}/x\bigr).
\end{equation}
Indeed the $e_i$-strings of the Ext trace can be taken at precisely
the fixed transverse degrees, since $e_i$ adds an $i$-colored box.
Their number is finite and all have started by $n=D$. Injectivity
at generic framing follows from the horizontal
$U_h(\mathfrak{sl}_2)$ as before. The Ext matrix entry still
vanishes when a target row exceeds the source row in that framing
by more than $r$, by the same zero second-rotation interval in
(4.20). Thus every initial column has finite support in $n$.
On a string starting at $n=n_0$, the rank-two Gaussian formula
following (2.57) applies verbatim, since only $e_i$ and the two
neighboring Cartan weights occur. With $h^2=Q$, their dependence
in (2.47) is $h^{d_i-d_{i-1}-i}$ and
$h^{d_{i+1}-d_i-i-1}$. The paired brackets are polynomials in
\[
 z+z^{-1},\qquad z=h^{r+1-D}(u_i/u_{i+1})Q^n,
\]
independently of $n_0$. This proves the involution. The rank-two
growth bound still applies. Namely, after removing the one-row
factor the relative product consists of finitely many integer
powers of $(1-\beta w)/(1-w)$, with each $w$ a monomial in $x$
and the parameters. These have finite nonzero limits at $x=0$
and $x=\infty$ whenever $w$ depends on $x$. The one-row factor
has growth at most $r$ at either end.

Write $c(x;V/U)$ for that one-row factor. The product displayed
above gives
\[
 c((V/U)x;V/U)=c(V/U;V/U)\,c(x;U/V),\qquad
 c(V/U;V/U)=c(Q^{-r-1};V/U).
\]
Applying \eqref{eq:ers-higher-trace-involution} followed by
\eqref{eq:ers-higher-stable-exchange} now gives
\[
 P_{i,\widehat d,s}(Q^{D-r-1}/x)
    =c(V/U;V/U)\,P_{i,\widehat d,s'}(x).
\]
The prefactor is independent of every transverse degree.

The stable polynomial agrees with the actual raw coefficient
already for $n\ge D-r$, including the convention that coefficients
at $n<0$ vanish. For an inadmissible top row one has
$1\le b-L\le D-n\le r$. Its continued top self product is
$\prod_{j=1}^r(1-Q^{b-L-j})/(1-Q^{-j})$, which vanishes.
All the other varying row intervals have nontrivial rotation or
framing character and are regular at generic finite $\kappa$.
This also treats $L<0$. In particular, if $r\ge D$ one can sum
the actual rational slice starting at $n=0$. Expanding it at the other
end gives $-\sum_{l\ge1}P_{i,\widehat d,s}(Q^{-l})Y^l$.
Its first $r-D$ coefficients vanish by the preceding interval.
Restoring the one-row factor in the reflected terms proves
\begin{equation}\label{eq:ers-higher-raw-slice}
 F_{s,\widehat d}(1/Y;\kappa)
 =-c(V/U;V/U)\,Y^{r+1-D}F_{s',\widehat d}(Y;\kappa),
 \qquad r\ge D .
\end{equation}
For each fixed slice this is an identity of rational functions and
includes every actual mode. In rank three the transposition
$(1,2)$ changes the cyclic variables by
\[
 (y_1,y_2,y_3)\longmapsto (1/y_1,y_1y_2,y_1y_3).
\]
In general $y_{i-1},y_{i+1}$ each acquire one factor of $Y$,
and other spectator coordinates stay fixed. Thus $Y^D$ is exactly
their contribution. The coordinate change preserves $p$.

There is also an evaluation identity with no restriction on $D$.
Writing $B^0_r(Y)=\prod_{j=-r}^{r}(1-Q^jY)$, one has
\begin{equation}\label{eq:ers-higher-raw-nodes}
 (B^0_rF_{s,\widehat d})(Q^j)
 =\big((V/U)Q^{r+D}\big)^j
       (B^0_rF_{s,\widehat d})(Q^{-j}),\qquad 1\le j\le r.
\end{equation}
Indeed the residues at these paired points come entirely from the
stable polynomial, since modifying finitely many modes adds a
polynomial in $Y$. Its paired Laurent coefficients are related by
\eqref{eq:ers-higher-trace-involution}. The uncanceled factors of
$B_r^0$ contribute $Q^{(2r+1)j}$ as in rank two. The factor
$Q^{Dj}$ is precisely the change of the spectator monomial on
exchanging the two coordinates at $Y=Q^j$.

Both conclusions pass to the stationary position-constant
normalization. For the evaluation one compares the two sides with
the indicated spectator shifts, which leave $p$ unchanged.
For reflection work in a finite transverse box where $D\le r$.
Multiplication by a scalar in $p$ uses only smaller transverse
degrees. The ratio of the two normalizing scalars has a regular
stationary limit through the required order. To see this, at the
transverse degree $d_j=b$ for every $j\ne i$ the new scalar
coefficient at $p^b$ is multiplied by the nonzero rational function
$Y^b F_{s',0}(Y;\kappa)$. The two normalized rational slices have
regular limits by coefficientwise stationary regularity and
interpolation of their stable polynomials. Induction on $b$
gives regularity of the scalar, also when the second framing is
specialized along $s'=s'(\kappa)$. Only $2b\le r$ is needed at
these diagonal degrees. At $\kappa=1$ the resulting framing
exchange is the transposition of $s_i,s_{i+1}$.

%% file: sections/laumon-higher-rank-theta.tex
\paragraph{The particle wave at one simple root.}
We give a local polynomial characterization of the stationary particle
wave valid for $N\ge3$. It uses the integer coupling $t=Q^{r+1}$.
In the cyclic variables put $Y_i=X_{i+1}/X_i$ for $i<N$ and
$Y_N=pX_1/X_N$, so that $p=\prod_jY_j$. Fix $i<N$, write $Y=Y_i$,
and set
\[
 B_i=\prod_{h=-r}^{r}\Theta_p(Q^hY),\qquad
 G=B_if,\qquad c=Q^r s_i/s_{i+1}.
\]
Here $f$ is the particle wave with its shift character removed and
with position-constant term one. Fix the powers $b=(d_j)_{j\ne i}$
of the other cyclic variables and let $G_b(Y)$ be their coefficient.
Write $D=d_{i-1}+d_{i+1}$ with cyclic indices. Then
\begin{equation}\label{eq:laumon-higher-rank-particle-slice}
 G_b(Y)\in\mathbb Q(Q,s)[Y],\qquad
 \deg_Y G_b\le r+D,\qquad
 G_b(Q^j)=(cQ^D)^jG_b(Q^{-j})\quad(1\le j\le r).
\end{equation}
This also holds at the affine simple root by cyclic permutation. In
particular the evaluations compare transposed positions. If $Y=Q^j$,
interchanging $X_i$ and $X_{i+1}$ takes $Y$ to $Q^{-j}$
and multiplies both adjacent cyclic variables by $Q^j$.
This accounts for the factor $Q^{Dj}$ in the coefficient identity.

To prove the assertion, write the first stripped particle operator as
\[
 \sum_{l=1}^N s_l t^{-(N-l)}
       \prod_{h\ne l}
       \frac{\Theta_p(tX_l/X_h)}{\Theta_p(X_l/X_h)}T_l,
 \qquad (T_lF)(X)=F(X_1,\ldots,QX_l,\ldots,X_N).
\]
In its conjugate by $B_i$, the pair $i,i+1$ has parameter $Q^{-r}$.
All other pair factors are unchanged. The two scalar coefficients
outside the products become
\[
 s_i Q^r t^{-(N-i-1)},\qquad s_{i+1}t^{-(N-i-1)}.
\]
This follows by canceling the end factors in $B_i/(T_lB_i)$.
Consequently, if $\sigma$ interchanges the two positions, the map
$G(X)\mapsto Y^rG(\sigma X)$ intertwines the conjugated operators
with the two framings exchanged. On the coefficient in degree $b$
this map is $G_b(Y)\mapsto Y^{r+D}G_b(1/Y)$.

Consider series whose coefficients belong to the spaces on the
right of \eqref{eq:laumon-higher-rank-particle-slice}. The conjugated
operator preserves these spaces. To check the evaluations compare its
values at $X$ and $\sigma X$ on $Y=Q^j$. The terms shifting either
of the two positions interchange, and use the input evaluations at
$j-1$ and $j+1$. The ratio of their scalar coefficients is $c$.
At $j=1$ no relation is needed at $Y=1$ to compare the inner
shifts. At $j=r$ the coefficient of the outer shift vanishes.
Each of the other shifts commutes with $\sigma$ and its product of
pair factors is invariant under $\sigma$.
In the expansion in the variables other than $Y$ the only possible
finite pole away from zero is a simple pole at $Y=1$ from the
paired terms. Their residues cancel by the input relation at $j=1$.
All other root factors can be expanded in the remaining cyclic
variables, since both cyclic intervals joining their endpoints
contain a variable different from $Y$. The operator is regular in
the cyclic chamber at zero. Its intertwining under
$G(X)\mapsto Y^rG(\sigma X)$ gives the same regularity for
$Y^{r+D}$ times the coefficient evaluated at $1/Y$. This bounds
the output degree as claimed.

For completeness the normalized particle wave belongs to these
invariant spaces. For fixed $b$ the coefficients of $Y^n$ with
$0\le n\le D$ are independent coordinates. Indeed the evaluation
matrix on the remaining columns $n=D+1,\ldots,D+r$ has entries
$Q^{jn}-(cQ^D)^jQ^{-jn}$. Removing the column factors
$Q^n-cQ^{D-n}$ gives a Vandermonde determinant in
$Q^n+cQ^{D-n}$, up to triangular row operations.
It is nonzero for generic parameters. In a finite transverse box,
solve the eigenvalue equation in increasing total transverse degree
and then in increasing $n$ in these coordinates. The operator has
nonnegative cyclic exponents and diagonal entries
$\sum_l s_lQ^{d_{l-1}-d_l}$, since $B_i$ is a chamber unit.
Only $d_1=\cdots=d_N=k$ has leading eigenvalue $\sum_l s_l$, and
the balanced coordinate $n=k$ is among those used, since $D=2k$.
Multiplication by $p^k$ preserves the spaces in
\eqref{eq:laumon-higher-rank-particle-slice}. The energy
coefficient at positive balanced degree multiplies the leading
coefficient one and is uniquely determined. The free balanced
coefficient of $G$ is fixed by the constant term of $G/B_i$.
The residual belongs to the same polynomial space in each slice.
Vanishing of its coefficients through $n=D$ therefore makes the
whole polynomial zero. This constructs the normalized eigenfunction
by uniqueness of the chamber recurrence.

The interchange of the two framings therefore gives the particle
reflection up to an invertible scalar series in $p$. Indeed the
intertwiner produces another regular chamber eigenfunction, and its
new leading coefficient is the highest coefficient in transverse
degree zero, nonzero by the Vandermonde determinant on columns
$0,\ldots,r-1$. Divide the reflected section by $B_i$ and normalize the resulting
wave by its position-constant series. Uniqueness identifies it with
the particle wave in the exchanged framing. To pass to $i=N$, replace $(X_1,\ldots,X_N)$ by
$(X_2,\ldots,X_N,pX_1)$ and rotate the framings.
Theta quasiperiodicity preserves the displayed stripped operator
under this change, and the cyclic normalization is preserved.

%% file: sections/laumon-higher-rank-induction.tex
\paragraph{The two walls and their intersection for three particles.}
Fix $Y=y_1$ and let the powers of $y_2,y_3$ be $b,c$. Put
$M=\max(b,c)$ and $D=b+c$. Suppose that the two normalized waves
agree at every degree whose two smallest entries have sum less than
$b+c$. The discrepancy at $(n,b,c)$ therefore vanishes for $n<M$.
The reflection in the other framing gives the same vanishing at the
opposite end of the polynomial obtained after multiplication by
$B_1$. More precisely, its possible exponents are
\[
              M,\ M+1,\ldots,\ r+b+c-M.
\]
The proof below takes account of the scalar in that reflection. When
$b\ne c$ this interval has at most $r$ entries, so the $r$ theta
evaluations determine them all. For $b=c=h$ there are $r+1$ entries.
The coefficient at the first exponent is the discrepancy at
$(h,h,h)$, which vanishes by position-constant normalization. This
is the extra datum needed where the two walls meet. For example,
at $(n,2,1)$ there are $r$ entries, from $2$ to $r+1$. At $(n,2,2)$
there are $r+1$ entries, from $2$ to $r+2$, and the coefficient at
$(2,2,2)$ supplies the missing condition.

\begin{theorem}\label{thm:ers-laumon-all-ranks}
Let $N\ge2$, and let the shift $Q$, coupling $t$, and ordered
spectral weights $s$ be generic. In the normalization of
Section~\ref{sec:ers-laumon-wave-proof}, the coefficientwise stationary
affine Laumon series, with its character $X^\lambda$ restored,
is the formal joint eigenfunction of the elliptic Ruijsenaars
Hamiltonians in the homogeneous cyclic chamber. The assertion
holds in every cyclic degree and specializes to $t=Q^{r+1}$ for
every $r\ge1$ at generic $Q,s$.
\end{theorem}

\begin{proof}
The case $N=2$ is Theorem~\ref{thm:ers-laumon-rank-two}. Let
$N\ge3$. Write $f^{\rm L}_s$ and $f^{\rm P}_s$ for the normalized
geometric and particle waves with their common leading character
removed. Both have position-constant series one. Fix an integer
$S_0\ge0$ and take $r\ge\max(1,S_0)$. We prove equality on the
whole set
\[
   S(d):=\sum_j d_j-\max_j d_j\ \le S_0 .
\]
Each step compares infinitely many degrees along a simple root, with
all the other degrees fixed. We work simultaneously at every permuted
framing. For a chosen simple root let $b=(d_j)_{j\ne i}$,
$Y=y_i$, $M=\max_{j\ne i}d_j$, and $D=d_{i-1}+d_{i+1}$.
In what follows $\sum_{j\ne i}d_j=S\le S_0$, so $D\le r$.
Rotate the cyclic cut to make this root an ordinary adjacent pair.

For each of the two waves put $G_s=B_i f_s$, and let $w_i$ stand
for the interchange of the two adjacent positions or framings.
On the finite set of transverse degrees of sum at most $S_0$,
the preceding calculations give
\begin{align}
 G_{s,b}(Q^j)
   &=\left(Q^{r+D}s_i/s_{i+1}\right)^jG_{s,b}(Q^{-j}),
       &&1\le j\le r,\label{eq:ers-all-rank-nodes}\\
 Y^r G_s(w_i X)&=C_{i,s}(p)G_{w_i s}(X).
       \label{eq:ers-all-rank-reflection}
\end{align}
The scalar in the second equation can be different for the two
waves and has invertible constant term. It suffices to retain its
coefficients for $(N-1)h\le S_0$. On the geometric side these formulas
follow from \eqref{eq:ers-higher-raw-nodes} and
\eqref{eq:ers-higher-raw-slice}. Indeed $B_i/B_r^0(Y)$ is invariant
under $Y\mapsto1/Y$ with $p$ fixed, and
$B_i(1/Y)=-Y^{-(2r+1)}B_i(Y)$. On the particle side they follow
from the local construction above. In particular each $G_{s,b}$
is a polynomial. For the geometric series its only possible finite
poles in $Y$ were cleared by $B_r^0(Y)$, and its formal expansion at
the origin has nonnegative powers.

Induct on $S$. Assume equality of the two waves when $S(d)<S$,
and equality of their scalar coefficients in
\eqref{eq:ers-all-rank-reflection} at $(N-1)h<S$ for every
simple root. There are no such assumptions at $S=0$.
Let $P_{s,b}(Y)$ be the difference of the two gauged polynomials in
degree $b$. Every smaller transverse sum has already been settled,
independently of the exponent of $Y$. Consequently
\[
 P_{s,b}(Y)= B_r^0(Y)\,[y^b](f^{\rm L}_s-f^{\rm P}_s),
 \qquad Y^M\mid P_{s,b}(Y).
\]
Here $[y^b]$ extracts only the transverse variables. The divisibility
follows since $n<M$ implies $S(d)<S$. It holds in the exchanged
framing as well.

Now subtract \eqref{eq:ers-all-rank-reflection} in transverse degree
$b$. Its left side is $Y^{r+D}P_{s,b}(1/Y)$. On the right, a scalar
coefficient at $p^h$ raises every transverse degree, and the exponent
of $Y$, by $h$. Contributions from an unaccounted scalar difference
can therefore occur only if $b_j\ge h$ for all $j\ne i$ and
$(N-1)h\ge S$. Together these imply $b_j=h=M$ for every
$j\ne i$. Such a contribution is a multiple of
$Y^M G_{w_i s,0}(Y)$ for one of the two waves. All other surviving
terms come from the difference polynomial in the exchanged framing
multiplied by a constant. The right side is thus divisible by $Y^M$,
also when $S=0$. We have proved the support bound
\begin{equation}\label{eq:ers-all-rank-wall-bound}
    \operatorname{supp}_Y P_{s,b}\subseteq
        [M,r+D-M]\cap\mathbb Z .
\end{equation}

Let $A=Q^{r+D}s_i/s_{i+1}$. The matrix of
\eqref{eq:ers-all-rank-nodes} on the remaining exponents has entries
$Q^{jn}-A^jQ^{-jn}$. Any $l\le r$ distinct columns are independent. Indeed, in the first $l$ rows factor $Q^n-AQ^{-n}$ from column $n$. The
remaining entries are monic polynomials of successive degrees in
$Q^n+AQ^{-n}$. These arguments are distinct at generic $Q,s$.
If $D<2M$, the interval in \eqref{eq:ers-all-rank-wall-bound}
has at most $r$ entries, so $P_{s,b}=0$. This settles these slices
first, for every $i$ and every framing at the current $S$.

The only remaining case is $D=2M$, with both neighbors equal to $M$.
There are at most $r+1$ entries, and the coefficient at $n=M$ is
the ungauged discrepancy there because $B_r^0(0)=1$. If all degrees
equal $M$, it vanishes by normalization. Otherwise, at the tuple
with $n=M$, choose a position of maximum degree next to a smaller
degree on the cyclic diagram. There is another position of maximum
degree, since the original root and both of its neighbors had value
$M$. For this new choice of root the maximum among the other
positions is still $M$, the transverse sum is still $S$, and the
sum of the two neighboring degrees is strictly less than $2M$.
That slice was just settled. For example, at $(M,M,M,l)$ with
$l<M$, the middle of the three consecutive maxima has two maximal
neighbors. The first maximum has neighbors $l,M$ and determines
the same coefficient. In both cases the first coefficient
in \eqref{eq:ers-all-rank-wall-bound} is zero, and the remaining
at most $r$ coefficients vanish by the same matrix calculation.
Every tuple of index $S(d)=S$ lies on one of these slices, by
choosing any maximal position. Since $B_r^0(0)=1$, the vanishing
of the gauged difference implies equality of the ungauged waves.

To complete the simultaneous induction when $S=(N-1)h$, compare
\eqref{eq:ers-all-rank-reflection} on the slice
$b_j=h$ for all $j\ne i$. The waves now agree throughout this
slice, and their lower scalar coefficients agree by induction. The
new scalar difference multiplies $Y^hG_{w_i s,0}(Y)$, whose first
nonzero coefficient is one before the multiplication by $Y^h$.
Thus the scalar coefficients agree at $p^h$ also. This includes
the initial scalar at $S=0$ and completes the integer-coupling proof
on the asserted set.

Finally fix a single cyclic degree $d$. We have proved equality there
at infinitely many $\beta=Q^{-r}$ with $r\ge\max(1,S(d))$. The
unscaled Laumon coefficient is Laurent polynomial in $\beta$ over
$\mathbb Q(Q,s)$ after the stationary limit. Indeed, the fixed-point Euler
denominators are independent of $\beta$, and the scalar used for
normalization has constant coefficient one. The particle coefficient
is rational in $t=Q/\beta$ by the chamber recurrence. Its off-diagonal
divisors are $\sum_l s_l(Q^{d_{l-1}-d_l}-1)$ and are independent
of $t$. Equality over the rational function field follows, and it
specializes back to every regular integer coupling, without any
bound on $d$. Restoring the character gives the first stationary
eRS equation. Each of the commuting higher Hamiltonians preserves
the simple normalized first eigenline at generic framing. Equivalently,
subtract its position-constant eigenvalue times the wave and apply
the same triangular first-operator recurrence with zero balanced
coefficients. The residual is zero. This proves the joint statement.
\end{proof}

%% file: sections/wilson-bulk-insertion.tex
\subsubsection{Exterior powers of the universal sheaf and the Wilson spectrum}
\label{sec:ers-wilson-bulk-insertion}
We test the insertion $[z^r]\Lambda_z(\mathcal E_F)$ directly. Use
$Q=e^{\epsilon_1}$, $q_2=e^{\epsilon_2}$ and the adjoint mass $Q_m=Q/t$.
Use $a_i$ for the weights in $W$ and take $s_i=a_i$ in the
energy comparison. An overall common factor in $s_i$ cancels from the
energy ratios at a fixed central character. All statements below are
coefficientwise in $p$, with generic equivariant parameters.

\paragraph{The one-box fixed points.}
For a box of framing color $i$, put
\[
 U_i=\prod_{j\ne i}
   \frac{(a_i-Q_m a_j)(Q a_j-Q_m a_i)}
        {(a_i-a_j)(Q a_j-a_i)} .
\]
The first instanton coefficient of the bulk-normalized virtual exterior
powers in the stationary limit is
\begin{equation}\label{eq:wilson-first-bulk}
 [p]\sum_{r\ge0}z^r\mathcal W_r(a;p)=
 -\frac{(1-Q_m)(Q-Q_m)}{Q Q_m^N}
 \sum_{i=1}^N U_i\,
       \frac{z a_i\prod_{j\ne i}(1+z a_j)}{1+z a_i/Q}.
\end{equation}
\begin{proof}
At this fixed point $V_F=a_i$. The tangent weights from
\cite[(4.9)--(4.12)]{QEllBKK} are $Q,q_2$ together with
$a_i/a_j$ and $Qq_2a_j/a_i$ for $j\ne i$.
The tangent character satisfies $T_F=Qq_2T_F^*$.
Thus its virtual character with the adjoint is $T_F-Q_mT_F^*$.
With the hyperbolic-sine Euler factors of \cite[(4.14)]{QEllBKK},
a tangent weight $y$ contributes $(Q_m-y)/(\sqrt{Q_m}(y-1))$.
The dimension $2N$ is even, so
\[
 \lim_{q_2\to1}(q_2-1)w_F
   =\frac{(1-Q_m)(Q-Q_m)}{Q_m^N(Q-1)}U_i .
\]
At the same point the ratio of the universal-sheaf insertion to its
empty-diagram value is
\[
 \frac{\Lambda_z(\mathcal E_F)}{\Lambda_z(W)}
   =\frac{(1+za_i/Q)(1+za_i/q_2)}
          {(1+za_i)(1+za_i/(Qq_2))}.
\]
Bulk division subtracts the empty-diagram insertion at order $p$.
Subtract one from the last quotient, divide by $q_2-1$, and set $q_2=1$.
The result is $-(1-Q^{-1})za_i/((1+za_i)(1+za_i/Q))$.
Multiplication by the tangent residue and $\Lambda_z(W)$ proves
\eqref{eq:wilson-first-bulk}. In particular for $N=3,r=1$ it gives
\cite[(4.37)]{QEllBKK} with $q=Q$, $\eta^2=t$ and their instanton
parameter equal to $p$. This checks the weight normalization without
rescaling the degree.
\end{proof}

\paragraph{Comparison with the published one-instanton formula.}
In degree one \eqref{eq:wilson-first-bulk} reads
\[
 [p]\mathcal W_1(a;p)=
 -\frac{(Q-t)(1-t)}{Q t^N}
 \sum_{i=1}^N a_i\prod_{j\ne i}
 \frac{(a_i-t a_j)(t a_i-Q a_j)}
      {(a_i-a_j)(a_i-Q a_j)} .
\]
This is the $U(N)$ formula obtained in joint work with Sciarappa
\cite[(2.27)]{WilsonKSc}. Equations (2.26) and (2.28) of that paper give the
$SU(N)$ normalization $\mathcal W_1/\mathcal A_1$.
In the variables $q=Q$, $t=\hbar^{-1}$ used to transcribe this
coefficient in \cite[(5.7), arXiv v3]{QLowADHM}, the corrected
formula for the \emph{particle energy} is
\begin{equation}\label{eq:ers-corrected-fundamental-energy}
\begin{aligned}
 E_1(a;p)={}&e_1(a)-p\,(1-\hbar)(1-\hbar^{-1}/q)\,e_1(a)\\
 &-p\,\frac{(1-\hbar^{-1})(q-\hbar^{-1})\hbar^N}{q}
       \sum_i a_i\prod_{j\ne i}
       \frac{(a_i-\hbar^{-1}a_j)(\hbar^{-1}a_i-q a_j)}
            {(a_i-a_j)(a_i-q a_j)}+O(p^2).
\end{aligned}
\end{equation}
Indeed $[p]\mathcal A_1=(1-\hbar)(1-\hbar^{-1}/q)$, and
$E_1=\mathcal W_1/\mathcal A_1+O(p^2)$ follows from the particle
calculation in \eqref{eq:wilson-first-pieri}. Thus the first
correction on the first line is absent for the raw $U(N)$ insertion.
The two corrected factors in the second line are
$1-\hbar^{-1}$ and $\hbar^{-1}a_i-q a_j$. The latter depends on
the relative framing weights.

\paragraph{Two special couplings and charge conjugation.}
There are two exact cases for the bulk insertion. At $t=Q$ one has $Q_m=1$, and every bulk
fixed-point weight is one before the stationary limit. At each fixed
instanton degree the sum is finite, and $\mathcal E_F$ specializes to
$W$ at $q_2=1$. The bulk-normalized insertion therefore gives
$\mathcal W_r(a;p)=e_r(a)$ as a formal series in $p$, with all positive-degree coefficients zero. At $t=1$ the translation of the first
ADHM matrix gives a tangent weight $Q$ at every nonempty diagram.
Its numerator vanishes at $Q_m=Q$ before taking the limit, so again
$\mathcal W_r(a;p)=e_r(a)$. In the character convention $s=a$ these
are exactly the eRS energies. Conjugation by $\Delta_p$ at $t=Q$
gives free shifts, and at $t=1$ the shifts are free already. Hence the ratios of the bulk insertions give the energy ratios at
both couplings for every $1\le r<N$. This argument specializes the
ordinary ADHM sum only.

Charge conjugation determines the conjugate fundamental energy.
Let $J$ act on positions by inversion followed by reversal of their
order. This operation preserves the chamber in the consecutive
position ratios. From \eqref{eq:quantum-ers-family} one reads off
\[
 \mathsf D_{N-r}(p)
   =t^{\binom{N-r}{2}-\binom r2}\Bigl(\prod_i T_i\Bigr)J\mathsf D_r(p)J ,
 \qquad 1\le r<N .
\]
If $s_i=t^{N-i}u_i$ are the spectral characters, where $u_i$ is the
shift character of the leading monomial, $J$ sends $s_i$ to
$t^{N-1}/s_{N+1-i}$. The total shift acts by
$t^{-\binom N2}\prod_i s_i$. Scaling all spectral characters by the
same number scales $E_r$ by its $r$th power, by conjugation with a
central monomial. On the normalized nonresonant chamber branch the
result is
\begin{equation}\label{eq:ers-wilson-conjugate-energy}
 E_{r}(s;p)=\Bigl(\prod_i s_i\Bigr)
               E_{N-r}(s_N^{-1},\ldots,s_1^{-1};p).
\end{equation}

Write $s^\vee=(s_N^{-1},\ldots,s_1^{-1})$ and $d=\prod_i s_i$.
By Theorem~\ref{thm:ers-wilson-all-ranks} and
\eqref{eq:wilson-fundamental-exact-factor},
\[
 E_{N-1}(s;p)=dE_1(s^\vee;p)=d\mathcal L_1(s^\vee;p)
 =d\,\frac{(p;p)_\infty(p/Q;p)_\infty}
           {(pt/Q;p)_\infty(p/t;p)_\infty}\,\mathcal W_1(s^\vee;p).
\]
The conjugate bulk prescription $d\mathcal W_1(s^\vee;p)$ is the
one used in rank three in \cite[(4.46)]{QEllBKK}. The prefactor
$\mathcal A_1^{-1}$ survives in the absolute energy and cancels in
ratios at fixed $Q,t,p$. For instance
$[p]\mathcal A_1^{-1}=t/Q+1/t-1-1/Q=2/3$ at
$(Q,t)=(1/2,1/3)$. This scalar correction applies to the fundamental
insertion and its conjugate. For pointwise exterior powers of higher
degree, \eqref{eq:wilson-first-bulk} already exhibits a framing-dependent
denominator at a single box.

%% file: sections/wilson-first-energy.tex
\paragraph{The first elliptic coefficient of the particle energies.}
Write $Q=q_s$ and $e_r(s)=e_r(s_1,\ldots,s_N)$, where $s_i$ are the
spectral characters for which $E_r(s;0)=e_r(s)$. For a dominant weight
$\lambda$ these are $s_i=t^{N-i}Q^{\lambda_i}$. The following calculation
uses the ordinary eRS operators \eqref{eq:quantum-ers-family} alone. Put
\begin{align*}
 R_i^+(s)&=\prod_{j\ne i}
   \frac{(t s_i-s_j)(Q s_i/t-s_j)}{(s_i-s_j)(Q s_i-s_j)},\\
 R_i^-(s)&=\prod_{j\ne i}
   \frac{(s_i/t-s_j)(t s_i-Q s_j)}{(s_i-s_j)(s_i-Q s_j)} .
\end{align*}
For generic parameters in the stationary chamber,
\begin{equation}
 [p]E_r(s;p)=\frac{(1-t)(1-Q/t)}{1-Q}
      \sum_{i=1}^N s_i\, e_{r-1}(s_1,\ldots,\widehat{s_i},\ldots,s_N)
                      \bigl(R_i^+(s)-R_i^-(s)\bigr).
 \label{eq:wilson-first-pieri}
\end{equation}
Here $[p]$ extracts the coefficient of $p$. The formula holds for all
$r$, including $r=N$, when the left side vanishes.

To prove this, first take a dominant integral weight and let $U$ and $V$
denote multiplication by $\sum_j X_j$ and $\sum_jX_j^{-1}$, respectively.
Expanding a theta ratio at the origin gives the first relative correction
$(1-t)v+(1-1/t)v^{-1}$ for $v=X_i/X_j$. In a summand with shifted
subset $I$, the commutator with $U$ inserts
$(Q-1)\sum_{i\in I}X_i$, and the commutator with $V$ inserts
$(Q^{-1}-1)\sum_{i\in I}X_i^{-1}$. Subtracting the internal
pairs in $I\times I$ by a double commutator gives the operator identity
\begin{align*}
 \frac{\mathsf D_{r,1}}{1-t}
 &=\frac{V[\mathsf D_{r,0},U]}{Q-1}
 -\frac{t^{-1} U[\mathsf D_{r,0},V]}{Q^{-1}-1}
 -\frac{(1-t^{-1})[[\mathsf D_{r,0},U],V]}
        {(Q-1)(Q^{-1}-1)} .
\end{align*}
In the diagonal Macdonald matrix element there are only two-step paths
returning to $\lambda$. The upward and downward Pieri coefficients
for the basis normalized by its value at $(t^{N-1},\ldots,1)$ are,
respectively,
\[
 \prod_{j\ne i}\frac{t s_i-s_j}{s_i-s_j},
 \qquad
 \prod_{j\ne i}\frac{s_i/t-s_j}{s_i-s_j}.
\]
Indeed, evaluation symmetry identifies multiplication by $\sum X_i$
and $\sum X_i^{-1}=e_{N-1}(X)/e_N(X)$ with the first Macdonald
operator and the $(N-1)$st divided by the $N$th in the spectral
variables \cite[Ch.~VI, \S6]{MacdonaldBook}. The products of coefficients
along $\lambda\to\lambda+e_i\to\lambda$ and
$\lambda\to\lambda-e_i\to\lambda$ thus give $R_i^+$ and $R_i^-$.
A factor vanishes if the intermediate weight fails to be dominant.
In the $i$th step the energy changes by
$(Q^{\pm1}-1)s_i e_{r-1}(s_1,\ldots,\widehat{s_i},\ldots,s_N)$.
Substitution in the commutators and projection onto $P_\lambda$
give \eqref{eq:wilson-first-pieri}.

For completeness, one can pass from partitions to generic spectral
characters at this order. Expand the chamber wave after removing its
leading character in $X_{i+1}/X_i$ and $p X_1/X_N$. Their product is
$p$. To extract its first energy coefficient the eigenvalue recursion
uses only the divisors of this monomial. Before the full product each
nonconstant monomial among those divisors has a nonzero relative weight.
The first trigonometric eigenvalue separates it from the leading weight
at generic $s$, so each recursion coefficient is rational in $s$.
At the full product the unknown wave coefficient cancels and determines
the energy coefficient. For dominant weights the Laurent support
bound $\lambda+j\phi$ at order $p^j$ given above ensures that
the symmetric eigenfunction has the same chamber expansion after its
leading monomial is removed. Thus its first energy coefficient is the
specialization of this rational function. The points
$s_i=t^{N-i}Q^{\lambda_i}$ are Zariski dense as the nonnegative
differences $\lambda_i-\lambda_{i+1}$ and $\lambda_N$ vary independently
for generic $Q$. This proves the rational identity in the generic
chamber as well.

%% file: sections/wilson-first-comparison.tex
\subsubsection{The full Wilson line and the particle energies}
\label{sec:ers-wilson-comparison}
Put $e(z)=\prod_{i=1}^N(1+zs_i)$, $E_0=\mathcal W_0=\mathcal L_0=1$.
The full line is normalized as in
Section~\ref{sec:ers-wilson-statements}. The bulk exterior series is
expanded at $z=0$ and may have terms of degree greater than $N$.

\paragraph{Comparison at one instanton.}
In the homogeneous chamber with $a=s$, at generic parameters in every
rank,
\[
 \mathcal L_r(s;p)=E_r(s;p)+O(p^2),\qquad 1\le r\le N.
\]
The contribution required in addition to the ordinary bulk residues
at one instanton is
\begin{equation}\label{eq:wilson-first-difference}
 [p]\left(\sum_{r=0}^N z^r E_r(s;p)
        -\sum_{r\ge0}z^r\mathcal W_r(s;p)\right)
       =\frac{e(z/t)e(zt/Q)}{e(z/Q)}-e(z).
\end{equation}
Consequently $E_1=\mathcal W_1/\mathcal A_1+O(p^2)$.
For every $2\le r<N$ a framing-independent scalar cannot in
general turn the bulk insertion $\mathcal W_r$ into the energy,
even at this order and at fixed determinant.

\begin{proof}
Write $c=(1-t)(1-Q/t)/(1-Q)$ and use $R_i^\pm$ from
\eqref{eq:wilson-first-pieri}. The bulk product in
\eqref{eq:wilson-first-bulk} is $U_i=(Q/t)^{N-1}R_i^-$.
Dividing the two generating series of first coefficients by $e(z)$
and subtracting therefore gives
\[
 c\sum_i\left(\frac{zs_iR_i^+}{1+zs_i}
       -\frac{zs_iR_i^-}{Q(1+zs_i/Q)}\right).
\]
To evaluate the sum, consider
\[
 \prod_{j=1}^N\frac{(tv-s_j)(Qv/t-s_j)}{(v-s_j)(Qv-s_j)} .
\]
It tends to one at infinity. Its residues at $s_i$ and $s_i/Q$ are
$-c s_i R_i^+$ and $c s_i R_i^-/Q$. Evaluating its partial fraction
expansion at $v=-1/z$ gives \eqref{eq:wilson-first-difference}.
The coefficient of $z$ on the right is
$-(1-t)(1-Q/t)e_1(s)/Q$. Expanding $\mathcal A_1$ proves the
fundamental comparison.

For the higher powers, take $s_1=A$ and fix the other characters.
For $r\ge2$ the coefficient of $A^r$ in the $z^r$ term on the right
of \eqref{eq:wilson-first-difference} equals
\[
 (-1/Q)^{r-2}(1/t-1/Q)(t/Q-1/Q).
\]
It comes from expanding $(1+zA/t)(1+ztA/Q)/(1+zA/Q)$.
This coefficient is nonzero at generic coupling, while $e_r(s)$
is linear in $A$. Thus $[p](E_r-\mathcal W_r)/e_r(s)$ varies with
the framing. It is homogeneous of degree zero, so the variation
persists on fixing $\prod_i s_i$. Equality of the two reference
ratios through order $p$ would require this expression to be constant.
It remains to compare with the full line. In the residue calculation
below, the extra line pole gives the first term on the right of
\eqref{eq:wilson-first-difference}, and division by the auxiliary
Abelian partition function supplies the second. The empty diagrams
give $e(z)$ on both sides. This proves the first assertion.
\end{proof}

\paragraph{A discrepancy on a single determinant fiber.}
Take $Q=1/2$, $t=1/3$ and rank three. The following weights
$s_i=t^{3-i}Q^{\lambda_i}$ have determinant $1/108$.
The entries in the last two columns are $[p](E_r-\mathcal W_r)/e_r(s)$.
\[
\begin{array}{c|c|cc}
 \lambda & s & r=1 & r=2 \\ \hline
 (2,0,0)&(1/36,1/3,1)&2/3&-89/40\\
 (1,1,0)&(1/18,1/6,1)&2/3&-104/25
\end{array}
\]
For the fundamental insertion the same Abelian factor works at both
points. For $r=2$ the difference between the last two entries is
$387/200$. The supplementary
calculations compare the full line with the absolute particle energies
through higher powers of $p$, including the middle exterior degree
in rank four. They also compare the normalized affine Laumon and
particle waves directly in cyclic degrees.

\input{sections/wilson-line-residue}

\input{sections/wilson-fundamental-normalization}

\input{sections/wilson-stationary-insertions}

\input{sections/wilson-folded-proof}

\input{sections/wilson-framing-boundary}

\input{sections/wilson-coupling-expansion}

\input{sections/wilson-rank-two-checks}

%% file: sections/wilson-line-residue.tex
\paragraph{Conventions for the two partition sums and the line.}
Use the integral of Hatsuda, Sciarappa and Zakany
\cite[(B.20), (B.24)--(B.30)]{WilsonHSZ}. Here $X$ denotes their
line variable. The rotations in this integral are reciprocal to
those of the one-box bulk calculation above. At finite second
rotation our dictionary is
\[
\begin{gathered}
 q_1=e^{-\epsilon_1}=Q^{-1},\qquad
 q_2=e^{-\epsilon_2}=\kappa^{-N},\qquad k=q_1q_2,\qquad
 u=\mu=Q_m^{-1}=t/Q,\qquad v=k/u,\\
 \alpha_l=a_l=s_l,\qquad Q_{\rm 5d}=p,\qquad
 w=X^{-1},\qquad z=-w,\qquad e(z)=\prod_l(1+za_l).
\end{gathered}
\]
The ordinary partition $F^{(l)}$ has column $i$ and row $j$, so
that a row of width $d$ has $1\le i\le d$. In the auxiliary
partition $\lambda$ we use row $i$ and column $j$. Both start at one.
The two sets of poles in (B.27) are
\[
\begin{array}{c|c|c}
 &\text{box weight}&\text{pole}\\ \hline
 F^{(l)}& b=a_l q_1^{i-1}q_2^{j-1}&\phi_b=\sqrt{k}\,b\\
 \lambda&c_{ij}=u^{i-1}v^{j-1}&\phi_{ij}=X/(\sqrt{k}\,c_{ij}).
\end{array}
\]
In the additive convention of \cite[(5.1)--(5.4)]{WilsonKim}
exponentiate $\phi_I$, $a_l$ and $M$ to obtain our integration
variable, $a_l$ and $X$, respectively. With
$\epsilon_+=(\epsilon_1+\epsilon_2)/2$ and Kim's mass $m$,
$e^{-(\epsilon_++m)}=u$ and $e^{-(\epsilon_+-m)}=v$.
Thus the two shifts $M+F(i,j)$ and $M+F(i,j)+2\epsilon_+$
in (5.3) correspond to $c_{ij}z$ and $kc_{ij}z$.
The box coordinates in these formulas specify the directions of
the weights even if a partition is drawn transposed.

Let $Z_{\rm bulk}=\sum_F p^{|F|}w_F$ and let $Z_{\rm aux}$ be the
Abelian partition function of (B.28), with rotations $u/k,1/u$,
mass $1/q_2$ and the same degree variable $p$. Write
$\chi_{\rm inst}(X)$ for the full numerator in (B.28). Its vacuum
is $X^{N/2}e(z)/\sqrt{\prod_l a_l}$. Removing the common monomial
at every order gives the following comparison, with the final
equalities proved below,
\[
\begin{aligned}
 \sum_{r\ge0}z^r\mathcal W_r
 &=\lim_{q_2\to1}\frac{\sum_F p^{|F|}w_F\Lambda_z(\mathcal E_F)}
                              {Z_{\rm bulk}},\\
 \sum_{r=0}^N z^r\mathcal L_r
 &=\lim_{q_2\to1}\frac{\sqrt{\prod_l a_l}}{X^{N/2}}\,
                 \frac{\chi_{\rm inst}(X)}{Z_{\rm bulk} Z_{\rm aux}}
   =\sum_{r=0}^N z^r E_r,\qquad
 \mathcal L_1=\mathcal W_1/\mathcal A_1 .
\end{aligned}
\]
The position constant term $\operatorname{CT}_X f_\kappa$ in the
wave normalization refers to the particle variables. It is independent
of the line variable. All divisions take place before specialization.

\paragraph{The additional residue of the Wilson-line observable.}
We check the dictionary at one instanton in
\eqref{eq:wilson-first-difference}. For a single integration variable $\phi$, the ordinary poles are
$\phi=\alpha_i\sqrt{k}$. At such a pole the line insertion is
\[
 e(z)\frac{(1+zq_1\alpha_i)(1+zq_2\alpha_i)}
              {(1+z\alpha_i)(1+zk\alpha_i)}
       =\Lambda_z(\mathcal E_F)
\]
for the one-box fixed point of color $i$. The bulk residue has diagonal
factor
\[
 \frac{k}{\mu}\frac{(1-\mu/q_1)(1-\mu/q_2)}
                      {(1-q_1)(1-q_2)}
\]
and for each $j\ne i$, with $\rho=\alpha_j/\alpha_i$, the additional
factor is
\[
 \frac{(1-\rho/\mu)(1-\mu\rho/k)}{(1-\rho)(1-\rho/k)} .
\]
These are precisely the bulk factors in \cite[(4.10)--(4.14)]{QEllBKK}. The reciprocal rotations and reciprocal mass in the displayed
dictionary convert the two tangent weights $\rho/k$ and $1/\rho$ to
the last expression. Thus the ordinary poles, followed by division
by the uninserted bulk series, give the virtual exterior insertion.

The line integrand also has the pole $\phi=X/\sqrt{k}$ in
\cite[(B.27)]{WilsonHSZ}. After extracting $e(z)$, the contribution
from the $N$ framing factors there is
\[
 \prod_i\frac{(1+z\mu\alpha_i)(1+z k\alpha_i/\mu)}
                {(1+z\alpha_i)(1+zk\alpha_i)} .
\]
The residue of the remaining line factor in $d\phi/\phi$ is
$-(1-q_1^{-1})(1-q_2^{-1})/(1-k^{-1})$. Multiplication by the
bulk prefactor in (B.20) gives the framing-independent factor
\[
 \frac{(1-\mu/q_1)(1-\mu/q_2)}{(1-\mu)(1-\mu/k)} .
\]
The auxiliary Abelian instanton series in (B.28) has exactly this
one-instanton coefficient. Indeed its rotations and mass are
$(q'_1,q'_2,\mu')=(\mu/k,1/\mu,1/q_2)$, and substitution in the
diagonal bulk factor above gives the displayed ratio.
Dividing by this Abelian series therefore subtracts the same scalar
times $e(z)$. At generic parameters its limit as $q_2\to1$ is one.
Subtracting the bulk virtual exterior insertion from the full line observable
at order $p$ gives the formal series
\[
 \frac{e(zt/Q)e(z/t)}{e(z/Q)}-e(z),
\]
expanded at $z=0$. In particular this calculation accounts for every
exterior degree in \eqref{eq:wilson-first-difference} at one instanton. The rational correction by itself need not be polynomial.
The result is an equality of the normalized line polynomial and
$\sum_{r=0}^N z^r E_r(s;p)$ modulo $p^2$, without a wavefunction assumption.
At higher instanton number the full integral includes further poles
indexed by a Young diagram for the line in addition to the $N$
ordinary diagrams \cite[\S5]{WilsonKim}. Polynomiality of this
observable by itself does not identify its coefficients with the
particle energies. A spectral identity is still needed.

%% file: sections/wilson-fundamental-normalization.tex
\paragraph{The fundamental Wilson line to all instanton orders.}
The extra line residues have a particularly simple effect on the
fundamental character. Let $\mathcal W_1(a;p)$ be the stationary
bulk-normalized universal-sheaf insertion, and let
$\mathcal L_1(a;p)$ be the coefficient of $z$, with $z=-X^{-1}$, in the full
stationary line of \cite[(B.24)--(B.30)]{WilsonHSZ}, with the tree
monomial removed as above. For generic parameters, coefficientwise in
$p$, whenever either stationary limit exists, so does the other, and
\begin{equation}\label{eq:wilson-fundamental-exact-factor}
 \mathcal L_1(a;p)=
 \frac{(p;p)_\infty(p/Q;p)_\infty}
      {(pt/Q;p)_\infty(p/t;p)_\infty}\,\mathcal W_1(a;p).
\end{equation}
Here $(y;p)_\infty=\prod_{j\ge0}(1-yp^j)$. In particular the
change of prescription is independent of the framing weights and of
the rank. We prove this directly at finite second rotation before
specializing to the stationary limit.

Keep the multiplicative conventions above. A residue in
\cite[(B.27)]{WilsonHSZ} consists of an ordinary $N$-tuple $F$
and an auxiliary partition $\lambda$, with poles
$\phi_b=\sqrt{k}\,b$ and $\phi_{ij}=X/(\sqrt{k}\,c_{ij})$.
The ordinary line insertion has constant
term one and linear coefficient
\[
 E_F=\sum_l a_l-(1-q_1)(1-q_2)\sum_{b\in F}b .
\]
Indeed its factor from each ordinary box is
$(1+zq_1 b)(1+zq_2 b)/((1+z b)(1+zk b))$ after extracting
$\prod_l(1+za_l)$. We now compute the dependence on one auxiliary
box $c=c_{ij}$. Its framing factor is
\[
 \prod_l\frac{(1+zuc a_l)(1+zvc a_l)}
                 {(1+zc a_l)(1+zkc a_l)} .
\]
Its constant term is one, and its linear coefficient is
$-c(1-u)(1-v)\sum_l a_l$. There is also a pair factor between the
auxiliary box and each ordinary box $b$. From (B.20) it is
$G(h)G(1/h)$ with $h=\phi_b/\phi_{ij}=-kbc z$ and
\[
 G(h)=\frac{(1-h)(1-kh)(1-uh/q_1)(1-uh/q_2)}
            {(1-q_1h)(1-q_2h)(1-uh)(1-uh/k)}.
\]
Both $G(0)$ and $G(\infty)$ equal one. Expansion at $h=0$ gives
\[
 G(h)G(1/h)
 =1-\frac{(1-q_1)(1-q_2)(1-u)(1-v)}{k}\,h+O(h^2).
\]
In fact, if $R(y)=(1-q_1 y)(1-q_2 y)/((1-y)(1-ky))$, direct
multiplication gives the rational identity
\[
 G(ky)G(1/(ky))=\frac{R(uy)R(vy)}{R(y)R(ky)}.
\]
Taken at $y=-bcz$, it gives the full mixed factor. Writing
$Y_F(z)=\Lambda_z(\mathcal E_F)$, the insertion at $(F,\lambda)$
after removing the tree monomial is therefore
\[
 Y_F(z)\prod_{(i,j)\in\lambda}
 \frac{Y_F(uc_{ij}z)Y_F(vc_{ij}z)}
      {Y_F(c_{ij}z)Y_F(kc_{ij}z)} .
\]
This determines all exterior degrees before taking a stationary
limit. In particular the linear coefficient is
\[
 E_F\left(1-(1-u)(1-v)\sum_{(i,j)\in\lambda}c_{ij}\right).
\]
The same separation can be read from the auxiliary-partition
expansion of the line in \cite[(5.3)]{WilsonKim} and
\cite[(2.18), (2.20)--(2.22)]{WilsonAKKS}. Products of the shifted
insertions in that expansion are evaluated at the same ordinary
fixed point.

At $z=0$ the remaining factors separate into the ordinary bulk
weight of $F$ and an auxiliary weight of $\lambda$. Indeed the
mixed factors have value one there, and after setting the ordinary
framing and $F$ empty the auxiliary factors are exactly those of
the single auxiliary brane. Its partition sum is the $U(1)$ factor
in \cite[(B.28)]{WilsonHSZ}, with rotations $u/k,1/u$ and mass
$1/q_2$. Thus at finite $q_2$ the normalized linear coefficient
is the product of the bulk-normalized expectation of $E_F$ and
the normalized auxiliary expectation of the displayed parentheses,
with instanton weight $p^{|\lambda|}$. This separation takes place
before summing over $F$, so poles in individual bulk residues do
not obstruct the argument.

As $q_2\to1$ the auxiliary mass tends to one. Each auxiliary
fixed-point weight tends to one, since the adjoint and tangent
factors then cancel box by box and the two auxiliary rotations
remain generic. Each coefficient of $p$ involves finitely many
auxiliary partitions. It remains to average over ordinary
partitions of weight $p^{|\lambda|}$, divided by their partition
sum. With $\lambda_i$ the length of row $i$,
\[
 1-(1-u)(1-v)\sum_{(i,j)\in\lambda}u^{i-1}v^{j-1}
   =(1-u)\sum_{i\ge1}u^{i-1}v^{\lambda_i}.
\]
The multiplicities of columns of each height $h$ are independent
with generating series $(1-p^h)^{-1}$. Hence the normalized
expectation of $v^{\lambda_i}$ is
$(p^i;p)_\infty/(vp^i;p)_\infty$. The $p$-binomial theorem gives
\[
 (1-u)\sum_{i\ge1}u^{i-1}
       \frac{(p^i;p)_\infty}{(vp^i;p)_\infty}
   =\frac{(p;p)_\infty(uvp;p)_\infty}
          {(up;p)_\infty(vp;p)_\infty}.
\]
One may first sum with $|p|,|u|<1$ and then continue each coefficient
rationally. Substituting $u=t/Q$, $v=1/t$ proves
\eqref{eq:wilson-fundamental-exact-factor}. The auxiliary factor and
its inverse are regular at $q_2=1$ and have constant term one, proving
the assertion on existence of the limits. Theorem~\ref{thm:wilson-folded-two} identifies this coefficient with
the first eRS energy in rank two at generic coupling. The all-rank identification follows from
Theorem~\ref{thm:ers-wilson-all-ranks}. Higher coefficients
in $z$ contain products of bulk characters, so this linear argument
does not extend by exterior powers.

%% file: sections/wilson-stationary-insertions.tex
\paragraph{Stationary insertions and the roots of the bulk character.}
The stationary limits of the full-line coefficients in
Theorem~\ref{thm:ers-wilson-all-ranks} exist in every rank. We give the
more precise factorization that we will need in rank two.
Keep the reciprocal bulk rotations $q_1=Q^{-1}$ and
$q_2=\kappa^{-N}$, put $w=-z$, and write $T_{a,d}$ for the
series indexed by color $a$ and row width $d$ in the proof of
Theorem~\ref{thm:ers-laumon-stationary}. In particular
$T_{a,d}=O(p^d)$. Define
\begin{equation}\label{eq:wilson-stationary-columns}
 B(w)=\prod_{a=1}^N\prod_{c\ge0}
   \left(1-ws_aq_1^c\exp\!\left(-N\sum_{d>c}T_{a,d}\right)\right),
 \qquad B_0(w)=\prod_{a=1}^N(ws_a;q_1)_\infty .
\end{equation}
For the infinite product one may first take $|q_1|<1$.
At every fixed instanton degree the correction $B/B_0$ has rational
coefficients in $w$ and the parameters. Thus the expressions with the
vacuum factor removed also have a formal interpretation.

\begin{proposition}\label{prop:wilson-stationary-moments}
At generic parameters, the bulk-normalized stationary value of
$Y_F(-w)=\Lambda_{-w}(\mathcal E_F)$ is $B(w)/B(q_1w)$.
The stationary value of any finite product of shifted copies of
$Y_F(-w)$ and their inverses is the product of their stationary
values. The same rule holds for the determinants $B_F$ defined below.
At order $p^k$, the possible poles of $B/B_0$ occur only at
$w=(s_aq_1^c)^{-1}$ with $0\le c<k$.
\end{proposition}

\begin{proof}
Let $n_{a,d}$ be the multiplicity of ordinary rows of width $d$.
The height of column $c$, counted from zero, is
$h_{a,c}=\sum_{d>c}n_{a,d}$. At finite second rotation, sum the
character of the boxes in each column. This gives
\[
 B_F(w)=\prod_{a,c\ge0}(1-ws_aq_1^c q_2^{h_{a,c}}),
 \qquad Y_F(-w)=\frac{B_F(w)}{B_F(q_1w)} .
\]
Indeed, $(1-q_2)$ times the box sum in column $c$ is
$s_aq_1^c(1-q_2^{h_{a,c}})$. Subtracting the sum of these
contributions from $\sum_{a,c}s_aq_1^c$ gives the character whose
exterior determinant is $B_F$.

Write $\epsilon=\log\kappa$. For a finite collection of scalars
$b_{a,d}$, inserting $\exp(\epsilon\sum b_{a,d}n_{a,d})$ into
the normalized bulk measure gives stationary value
$\exp(\sum b_{a,d}T_{a,d})$. To see this, in the labeled-component
argument of Theorem~\ref{thm:ers-laumon-stationary} add a distinguished
vertex. It has only edges to a single object of type $(a,d)$,
with leading weight $\epsilon b_{a,d}$. Components disjoint from the
vertex give the bulk denominator. A connected component incident to
the vertex contributes in degree zero in $\epsilon$ only when its
incidence graph is a tree. The branches at the vertex have generating
series $T_{a,d}$ and form an unordered set. This gives the stated
exponential, including the empty component. The bulk and the
empty-remainder weights have the same highest homogeneous interactions,
as proved in the bulk comparison following that theorem, so they have
the same $T_{a,d}$.

Consequently expectation followed by the stationary limit acts on
Laurent monomials in the column variables $q_2^{h_{a,c}}$ by the
substitution
\[
 q_2^{h_{a,c}}\longmapsto\exp\!\left(-N\sum_{d>c}T_{a,d}\right).
\]
It is multiplicative on this algebra. At order at most $p^k$ all
columns $c\ge k$ can be replaced by their vacuum factors before
taking expectations. For the remaining finitely many factors expand
also at $w=0$. Each Taylor coefficient of a product of determinants
or their inverses is a polynomial in the column variables. This proves
the factorization there and hence as a meromorphic identity in $w$
after restoring the explicit vacuum factors. In the quotient $B/B_0$
a nonconstant correction from column $c$ starts at $p^{c+1}$
and has denominator $1-ws_aq_1^c$, proving the last assertion.

In the full line, the auxiliary partition of size $m$ already carries
$p^m$. Each term is a finite product of shifted $Y_F$'s and their
inverses as above. The auxiliary weights are regular at $q_2=1$ and
become one there. Their shifts may depend on $q_2$ regularly, without
changing the substitution, by the same Taylor argument. The two
vacuum partition functions divide out the unmarked bulk and the
auxiliary partition sum. This proves stationary existence for every
full-line coefficient.
\end{proof}

%% file: sections/wilson-folded-proof.tex
\paragraph{Normalization of the full line in arbitrary rank.}
\begin{shufflelemma}[Extremal coefficients of the Wilson polynomial]
At finite second rotation the coefficient of $z^0$ in the full line
after both divisions and removal of the vacuum monomial is one.
The coefficient of $z^N$ is $\prod_l a_l$. These identities hold
coefficientwise in $p$ and persist in the stationary limit.
\end{shufflelemma}
\begin{proof}
Polynomiality in degree at most $N$ follows from the cancellation
of poles and the growth bound in \cite[\S5]{WilsonKim}. To determine
the two coefficients in our normalization, fix $(F,\lambda)$
before summing residues. In $Y_F(z)/e(z)$ each ordinary box factor
has value one at zero and at infinity since $q_1q_2=k$. Thus
$Y_F(0)=1$ and $Y_F(z)/z^N\to\prod_l a_l$ as $z\to\infty$.
For each auxiliary box $c=c_{ij}$ the full factor, including its
interactions with $F$, satisfies
\[
 \frac{Y_F(ucz)Y_F(vcz)}{Y_F(cz)Y_F(kcz)}
 \longrightarrow
 \begin{cases}
 1 & (z\to0),\\
 (uv/k)^N=1 & (z\to\infty).
 \end{cases}
\]
After extracting the framing determinant at infinity, the remaining
weight at either endpoint is the product of the ordinary and auxiliary
weights. Their sum at each degree is the corresponding coefficient
of $Z_{\rm bulk}Z_{\rm aux}$. This series has constant term one, so
division gives the asserted endpoints. Proposition~\ref{prop:wilson-stationary-moments}
gives the stationary limit of all the intervening coefficients.
\end{proof}

\paragraph{The full Wilson line and the two-particle eigenvalue.}
\begin{theorem}\label{thm:wilson-folded-two}
For two particles at generic $Q,t,s_1,s_2$, the normalized stationary
line polynomial, with $w=-z$, is
\[
 1-E_1(s;p)w+s_1s_2w^2 .
\]
In particular, the all-orders relation between the first particle
energy and the bulk universal-sheaf insertion is
\[
 E_1(s;p)=\mathcal L_1(s;p)=
 \frac{(p;p)_\infty(p/Q;p)_\infty}
      {(pt/Q;p)_\infty(p/t;p)_\infty}\,\mathcal W_1(s;p).
\]
The identity is coefficientwise in $p$ and does not require an
integral coupling or a partition specialization of the spectral parameters.
\end{theorem}

\begin{proof}
Use $q_1=Q^{-1}$, $u=t/Q$ and $v=1/t$, so that $Quv=1$.
Take $|Q|>1$ at first. We use the function $B$ of
\eqref{eq:wilson-stationary-columns}. For a finite virtual character
$C=\sum_b m_b b$ in multiplicative weights, write
$[C]_B(w)=\prod_b B(bw)^{m_b}$. For a partition $\lambda$ put
\[
 C_{\alpha,\beta}(\lambda)=1-(1-\alpha)(1-\beta)
   \sum_{(i,j)\in\lambda}\alpha^{i-1}\beta^{j-1}
 =\sum_{(i,j)\in A(\lambda)}\alpha^{i-1}\beta^{j-1}
  -\alpha\beta\sum_{(i,j)\in R(\lambda)}\alpha^{i-1}\beta^{j-1},
\]
where $A$ and $R$ are the addable and removable boxes and $i$ indexes rows.
Denote the normalized stationary line by $\chi(w)$. Its residue
expansion above and Proposition~\ref{prop:wilson-stationary-moments}
give
\begin{equation}\label{eq:wilson-folded-characters}
 \chi(w)=
 \frac{\displaystyle\sum_{\lambda}p^{|\lambda|}
        [(1-Q^{-1})C_{u,v}(\lambda)]_B(w)}
      {\displaystyle\sum_{\lambda}p^{|\lambda|}} .
\end{equation}
Indeed, at stationarity the auxiliary weights are one, and each shifted
copy of the ordinary insertion has value $B(w)/B(Q^{-1}w)$ at the
corresponding argument. By the preceding lemma, with $z=-w$, we have
$\chi(w)=1-\mathcal L_1 w+s_1s_2w^2$.

Introduce a second partition sum
\[
 \mathcal X(w)=\sum_{\mu}p^{|\mu|}[(u-1)C_{Q,v}(\mu)]_B(w).
\]
We claim that
\begin{equation}\label{eq:wilson-folded-bilinear}
 \sum_{j\in\mathbb Z}(-1)^jp^{j(j-1)/2}\,
      \chi(wu^j)\mathcal X(wQ^{-j})=0 .
\end{equation}
This is a multiplicative application of the partition involution of
Grekov and Nekrasov \cite[Appendix~A, (9.8)--(9.12)]{GN}.
Indeed, multiply by the denominator in
\eqref{eq:wilson-folded-characters}. For a triple $(j,\lambda,\mu)$
the two factors have combined character
\[
 (1-Q^{-1})u^j C_{u,v}(\lambda)
       +(u-1)Q^{-j}C_{Q,v}(\mu).
\]
Multiplying this character by $-Q$ gives exactly the invariant
character of their involution for $l=j-1$ and
$(q_1,q_3,q_4)=(Q,u,v)$ in their notation.
To describe the pairing, extend partitions by zero rows.
If $\mu_1+l\ge\lambda_1$, move the first row of $\mu$ to the
top of $\lambda$, changing its length to $\mu_1+l$, and replace
$l$ by $l-1$. Otherwise move the first row of $\lambda$ to the top
of $\mu$, changing its length to $\lambda_1-l-1$, and replace $l$
by $l+1$. The moves are inverses. For a row of length $L$ prepended to $\lambda$,
the box sum gives
$C_{\alpha,v}((L,\lambda))=\alpha C_{\alpha,v}(\lambda)+(1-\alpha)v^L$.
Applying this identity to the two moved rows, with $Quv=1$, shows
that their combined character is unchanged. The moves preserve $j(j-1)/2+|\lambda|+|\mu|$ and reverse $(-1)^j$.
Applying $[\,\cdot\,]_B$ therefore cancels the paired terms
even for $p$-dependent $B$. There are finitely many triples in
each degree.

We now take residues at $w_n=Q^n/s_1$, $n\in\mathbb Z$. It is
important that higher poles disappear before this step. For
$[p^k]\mathcal X$, only $|\mu|\le k$ contributes. With
$c_{ij}=Q^{i-1}v^{j-1}$ its unweighted summand is
\[
 \prod_{(i,j)\in A(\mu)}\frac{B(uc_{ij}w)}{B(c_{ij}w)}
 \prod_{(i,j)\in R(\mu)}\frac{B(c_{ij}w/u)}{B(c_{ij}w)} .
\]
Here $Qv=1/u$. At $n$ sufficiently large, every shifted $B/B_0$
and its formal inverse are regular through degree $k$ by
Proposition~\ref{prop:wilson-stationary-moments}. For generic
parameters only column one contributes zeros of the bare denominators.
There is one addable box in column one. There is also a removable box
in that column precisely when a row has length one. In that case
there is an addable box in column two, whose numerator contributes
one zero since $uv=Q^{-1}$. Thus the bare product has at most a
simple pole for all large $n$. At $n<-k$ no term has a pole. Indeed,
the indices $n+i-1$ for column-one denominators are negative since
$i-1\le|\mu|$. The only other shift on this orbit is the
column-two numerator with index $n+i-2$, also negative. Neither
$B_0$ nor the finite corrections have a zero or pole there that
could give a pole of the summand.

It remains to control the finitely many intermediate points.
At $p=0$ we have $\mathcal X(w)=B_0(uw)/B_0(w)$ with only
simple poles on this orbit. Induct on $k$. If $[p^k]\mathcal X$
had a pole of order greater than one, let $d$ be the largest such
order on the orbit and let $h_n$ be the coefficient of
$(w/w_n-1)^{-d}$. In degree $k$ in
\eqref{eq:wilson-folded-bilinear}, all lower coefficients of
$\mathcal X$ have at most simple poles by induction, and every
coefficient of $\chi$ is a polynomial. Therefore
\[
 \chi_0(w_n)h_n=\chi_0(uw_n)h_{n-1},\qquad
 \chi_0(w)=(1-s_1w)(1-s_2w).
\]
For generic parameters $\chi_0(uw_n)\ne0$ on the entire orbit.
Since $h_n=0$ for all sufficiently large $n$, downward induction
contradicts the choice of $d$. This proves simplicity to all orders.

Let $x_n$ be the coefficient of $(w/w_n-1)^{-1}$ in $\mathcal X(w)$.
The lower bound just proved gives $x_n=O(p^{\max(0,-n)})$ and the
bare product gives $x_0|_{p=0}\ne0$. Define $f_n=u^{-n}x_n/x_0$.
The change $w\mapsto wQ^{-j}$ preserves the chosen local coordinate
at the corresponding point $w_{n-j}$. Taking the simple pole in
\eqref{eq:wilson-folded-bilinear} and dividing out the common
factor therefore gives
\[
 \sum_{j\in\mathbb Z}(-1)^jp^{j(j-1)/2}
 \big(s_1 Q^{j-n}t^{-j}+s_2 Q^{n-j}t^j-\mathcal L_1\big)f_{n-j}=0.
\]
In fact the expression in parentheses is $\chi(w_nu^j)/(w_nu^j)$.
This is exactly \eqref{eq:ers-laumon-theta-recursion} for
$f=\sum_n f_n y^n$ with $a=s_1/s_2$ and candidate energy
$\mathcal L_1$. The lower bound places $f$ in the chamber
$[[y,p/y]]$ over the meromorphic coefficient field, and its constant
mode is identically one. The chamber recursion has a unique normalized
wave and energy. At a nonzero relative mode $n$ its diagonal gap is
$s_1(Q^{-n}-1)+s_2(Q^n-1)$, nonzero generically, and the zero mode
fixes each new energy coefficient. Hence $\mathcal L_1=E_1$.
Both sides have rational coefficients in the parameters, so the
initial restriction $|Q|>1$ can be dropped. Equation
\eqref{eq:wilson-fundamental-exact-factor} gives the final formula.
\end{proof}

\paragraph{The folded equations in arbitrary rank.}
Let $\chi_N(w)=\sum_{r=0}^N(-w)^r\mathcal L_r(s;p)$.
The lemma on extremal coefficients gives $\mathcal L_0=1$ and
$\mathcal L_N=\prod_i s_i$.
Neither the partition involution nor the pole count involves the
number of colors. At a point of the orbit of a single framing the
vacuum factors for the other colors are units for generic $s$.
Thus for each $1\le a\le N$ there is a nonzero sequence of residues
$x^{(a)}_n$ with $x^{(a)}_0=1$, satisfying
\[
 \sum_{j\in\mathbb Z}(-1)^jp^{j(j-1)/2}
  \chi_N\!\left(\frac{Q^n}{s_a}u^j\right)x^{(a)}_{n-j}=0,
 \qquad x^{(a)}_n=O\!\left(p^{\max(0,-n)}\right).
\]
Indeed the downward induction only uses that
$\chi_N(uw_n)|_{p=0}=\prod_i(1-s_iuw_n)$ does not vanish.
For two particles there is just one relative coordinate, so this is
the particle Fourier equation after the rescaling in the proof.
For higher rank we compare the scalar recurrences on several framing
orbits with a restriction of the joint particle equations.

\input{sections/wilson-separated-energies}

\input{sections/wilson-string-evaluation}

%% file: sections/wilson-separated-energies.tex
\paragraph{Recovering the energies from the framing orbits.}
For $u=t/Q$, write $z_a=1/s_a$ and
$\chi_0(w)=\prod_{i=1}^N(1-s_iw)$.
The following uniqueness argument is independent of the origin of
the polynomial. A candidate $P(w;p)$ has vacuum value $\chi_0$,
constant term $P(0;p)=1$, and leading coefficient
$(-1)^N\prod_i s_i$ independent of $p$. On orbit $a$ the equation is
\begin{equation}\label{eq:wilson-orbit-reconstruction}
 \sum_{j\in\mathbb Z}(-1)^j p^{j(j-1)/2}
     P(z_a Q^n u^j;p)\,x^{(a)}_{n-j}=0,\qquad
 x^{(a)}_0=1,\qquad x^{(a)}_n\in p^{\max(0,-n)}\mathbb K[[p]],
\end{equation}
over the generic coefficient field $\mathbb K=\mathbb Q(Q,t,s_1,\ldots,s_N)$
or an extension. We assume $\chi_0(z_aQ^n)\ne0$ for $n\ne0$.

\begin{lemma}\label{lem:wilson-orbit-uniqueness}
If such sequences exist on any $N-1$ distinct framing orbits,
they determine $P(w;p)$ uniquely to all orders. Once $P$ is
given, the normalized sequence on each orbit is unique.
\end{lemma}
\begin{proof}
At $p=0$ only $j=0,1$ occur. The negative modes vanish and the
positive modes follow successively from $x_0^{(a)}=1$. Now fix
$k\ge1$. In degree $k$, the new sequence coefficients enter only
as $\chi_0(z_aQ^n)[p^k]x_n^{(a)}$ and
$-\chi_0(z_aQ^nu)[p^k]x_{n-1}^{(a)}$. If $n<0$, the
new polynomial coefficient $P_k=[p^k]P$ multiplies vacuum
modes at $n$ or $n-1$, both zero. Starting at $n=-k$ and
increasing $n$, division by $\chi_0(z_aQ^n)$ determines all
the new negative modes. This uses only lower instanton degrees
and the support condition. The equation at $n=0$ now gives
\begin{equation}\label{eq:wilson-zero-mode-value}
 P_k(z_a)=R_{a,k},\qquad
 R_{a,k}=-[p^k]\sum_{j\in\mathbb Z}(-1)^jp^{j(j-1)/2}
       P_{<k}(z_a u^j;p)x^{(a)}_{-j},
\end{equation}
where $P_{<k}=\sum_{l<k}p^lP_l$. There is no term
$P_k(z_a u)x_{-1}^{(a)}|_{p=0}$. The right side is now known.
Indeed $j=1$ uses the negative mode just computed, $j=0$ uses the
normalization, and all other terms use lower degrees.
Since $P_k(0)=0$ and $\deg P_k\le N-1$, the polynomial
$P_k(w)/w$ has degree at most $N-2$ and is determined by its
values $R_{a,k}/z_a$ at $N-1$ distinct $z_a$. Substitution into
the positive-mode equations then gives each new positive mode,
in order, by the same nonzero diagonal divisor. This proves the
two assertions by induction.
\end{proof}

For three particles, write
$P(w;p)=1-C_1(p)w+C_2(p)w^2-s_1s_2s_3w^3$.
Put $d_a=R_{a,k}/z_a$. Then the zero modes at any two distinct
framings give the two noncentral coefficients
\begin{equation}\label{eq:wilson-three-energies}
 [p^k]C_1=\frac{z_1d_2-z_2d_1}{z_2-z_1},
 \qquad [p^k]C_2=\frac{d_2-d_1}{z_2-z_1}.
\end{equation}
The third equation tests $d_3=-[p^k]C_1+z_3[p^k]C_2$.
For instance, at $k=1$ the two modes needed on orbit $a$ are
$[p]x^{(a)}_{-1}=\chi_0(z_a/(Qu))/\chi_0(z_a/Q)$ and
$x^{(a)}_1|_{p=0}=\chi_0(z_aQu)/\chi_0(z_aQ)$. Hence
\[
 R_{a,1}
  =\frac{\chi_0(z_a u)\chi_0(z_a/(Qu))}{\chi_0(z_a/Q)}
   +\frac{\chi_0(z_a/u)\chi_0(z_aQu)}{\chi_0(z_a Q)} .
\]
The determinant supplies the cubic coefficient without a further
normalization. To identify $C_1,C_2$ with the actual particle
energies we now derive \eqref{eq:wilson-orbit-reconstruction}
independently from the joint particle equations.

%% file: sections/wilson-string-evaluation.tex
\paragraph{Specializing the particle eigenfunction.}
We produce a solution of the separated equation directly from the
particle operators. Put $b=Q/t$ and $m=N-1$. Write $E_r=E_r(s;p)$
for the chamber energies, with $E_0=1$ and $E_N=\prod_i s_i$.
The coupling involution of \cite[Theorem~2.9, (2.55)--(2.56)]{QEllLNS}
keeps the spectral tuple fixed. In their notation, with $q=Q$,
\[
 \varepsilon^{(r)}(s;p\mid Q,b)=\varepsilon^{(r)}(s;p\mid Q,t)
 =E_r(s;p),\qquad b=Q/t .
\]
Here the argument on the right of their (2.56) is the spectral
tuple $s$, printed as $x$ in that display. The wave itself acquires
the factor in (2.55). Thus the following restriction may use coupling
$b$ even though the target particle system has coupling $t$.
First take a partition
$\lambda$ of length at most $N$ and set $s_i=b^{N-i}Q^{\lambda_i}$.
Let $P_\lambda(X;p)$ be the symmetric elliptic deformation of the
Macdonald polynomial at coupling $b$. Its eigenvalues are the
specializations of the chamber energies
\cite[Theorems~2.2, 2.6 and the discussion following (2.50)]{QEllLNS}.

Restrict $P_\lambda$ to $(1,b,\ldots,b^{m-1},y)$ and call the result
$F(y)$. In the particle operator \eqref{eq:quantum-ers-family}
at coupling $b$, a subset that shifts $b^i$ while leaving $b^{i+1}$
unshifted has a zero factor $\Theta_p(1)$. Thus the shifted positions
in the progression form a terminal segment. For $0\le r\le m$, let
$F_r(y)$ be the same evaluation with the last $r$ entries of the
progression multiplied by $Q$, so $F_0=F$. Set
\[
 C_r=\frac{\prod_{k=m-r+1}^m\Theta_p(b^k)}
              {\prod_{k=1}^r\Theta_p(b^k)},\qquad
 G_r(y)=b^{r(r+1)/2}C_r F_r(y),\qquad G_{-1}=G_N=0 .
\]
The subscripts on $F_r$ specify only shifts of the progression.
In particular the variable $y$ is still free in $F_m$.
At generic $b$, all denominators internal to the progression are
units as formal series in $p$. Since each coefficient of $P_\lambda$
is a Laurent polynomial, this evaluation gives identities in $y$.

The equations of the commuting family reduce to
\begin{equation}\label{eq:wilson-fused-tail}
 E_r\Theta_p(b^{r-m}y) F(y)
   =\Theta_p(b^{-m}y)G_r(y)+\Theta_p(by)G_{r-1}(Qy),
 \qquad 0\le r\le N .
\end{equation}
Indeed, for a terminal segment of length $r$ the internal theta
quotients telescope to $C_r$. If the free position is unshifted, its
interaction is
$\Theta_p(b^m/y)/\Theta_p(b^{m-r}/y)
 =b^r\Theta_p(b^{-m}y)/\Theta_p(b^{r-m}y)$.
If it is shifted, the terminal segment has length $r-1$ and the
remaining interaction is $\Theta_p(by)/\Theta_p(b^{r-m}y)$.
Including the factor $b^{\binom r2}$ gives the displayed equations.
The endpoints are respectively $G_0=F$ and the common shift of
all $N$ positions.

For three particles the progression consists of $1,b$.
The two noncentral equations and the central shift are
\[
\begin{aligned}
 E_1\Theta_p(y/b)F(y)&=\Theta_p(y/b^2)G_1(y)+\Theta_p(by)F(Qy),\\
 E_2\Theta_p(y)F(y)&=\Theta_p(y/b^2)G_2(y)+\Theta_p(by)G_1(Qy),\\
 G_2(Qy)&=E_3F(y).
\end{aligned}
\]
Thus the two intermediate evaluations can be eliminated while
retaining both $E_1$ and $E_2$.
In general, evaluate the $r$th equation at $Q^{-r}y$, multiply it by
\[
 (-1)^r\prod_{j=1}^r
      \frac{\Theta_p(b^{-m}Q^{1-j}y)}{\Theta_p(bQ^{-j}y)}
\]
and sum over $0\le r\le N$. Every $G_r$ cancels with its occurrence
in the next equation. Set $Y=b^m/y$. Using
$\Theta_p(z^{-1})=-z^{-1}\Theta_p(z)$ gives
\[
 \sum_{r=0}^N(-1)^r b^{-mr}E_r\,\Theta_p(t^rY)
  \prod_{j=1}^r\frac{\Theta_p(Q^{j-1}Y)}{\Theta_p(Q^jY/b^N)}
  F\!\left(\frac{b^m}{Q^rY}\right)=0 .
\]
Choose a unit $g(Y)$ in the cyclic chamber $[[Y,p/Y]]$ satisfying
\[
 \frac{g(QY)}{g(Y)}=\frac{\Theta_p(Y)}{\Theta_p(QY/b^N)} .
\]
The logarithm of the theta quotient has zero $Y$-constant term by
the Jacobi product. Dividing the coefficient of each nonzero mode
$Y^n$ by $Q^n-1$ gives $\log g$, with zero constant mode.
Since $s_1=b^m Q^{\lambda_1}$, the series
$h(Y)=Y^{\lambda_1}g(Y)F(b^m/Y)$ satisfies
\begin{equation}\label{eq:wilson-particle-separated}
  \sum_{r=0}^N(-s_1^{-1})^r E_r\,\Theta_p(t^rY)h(Q^rY)=0 .
\end{equation}
Expanding $\Theta_p$ by the Jacobi series and writing
$h(Y)=\sum_n h_n(p)Y^n$ gives exactly the folded recurrence on
the orbit $Q^n/s_1$, with $\sum_r(-w)^rE_r$ as its polynomial.

The support condition follows from the dominance bound
\cite[(2.20)]{QEllLNS}. At order $p^k$ the largest exponent of any
one position in $P_\lambda$ is at most $\lambda_1+k$.
Hence $Y^{\lambda_1}F(b^m/Y)$ belongs to $[[Y,p/Y]]$, as does $h$.
The coefficient $h_0(0)$ is nonzero for generic parameters.
Indeed at $p=0$ it is the coefficient of $y^{\lambda_1}$ in
$P_\lambda(1,b,\ldots,b^{m-1},y)$ times a nonzero scalar.
This rational function of $Q,b$ is nonzero already at $b=Q$ with
$0<Q<1$, where the Schur polynomial has nonnegative coefficients and
contains the monomial of highest exponent $\lambda_1$ in $y$.
The specialization here tests just this coefficient of the ordinary
Macdonald polynomial. Thus the entire series $h_0(p)$ is a unit,
and division by it fixes $h_0(p)=1$ in the separated equation.

It remains to pass from integral $\lambda$ to arbitrary framings.
For a fixed candidate polynomial with coefficients $E_r$, solve the
separated recurrence away from mode zero and set $h_0(p)=1$. At
each degree and mode this only involves rational operations on finitely
many coefficients. The diagonal divisor at mode $n\ne0$ is
$\prod_i(1-s_iQ^n/s_1)$, which is nonzero on the partition
specializations at generic $Q,b$. The residual at mode zero at each
degree is therefore a rational function of $s$ over
$\mathbb Q(Q,b)$. Equation~\eqref{eq:wilson-particle-separated}
shows it vanishes on all the specializations above. They are Zariski
dense because the successive ratios of the $s_i$ and $s_N$ are
fixed nonzero multiples of independent $Q^{\lambda_i-\lambda_{i+1}}$
and $Q^{\lambda_N}$, with all exponents ranging independently over
the nonnegative integers. Thus every residual vanishes identically.
Finally, the rotation of \cite[Theorem~2.8, (2.53)--(2.54)]{QEllLNS}
acts on the normalized wave by the simultaneous substitution
\[
 (X_1,\ldots,X_N\,;\,s_1,\ldots,s_N)
 \longmapsto (X_2,\ldots,X_N,pX_1\,;\,s_2,\ldots,s_N,s_1).
\]
The factor $p$ preserves the cyclic chamber. The energies therefore
satisfy $E_r(s_2,\ldots,s_N,s_1;p)=E_r(s;p)$. Applying this rotation
after continuation to generic $s$ gives a solution on each orbit
$Q^n/s_a$ with the same energy polynomial.

\begin{proof}[Proof of Theorem~\ref{thm:ers-wilson-all-ranks}]
The residues of the full line give normalized solutions of
\eqref{eq:wilson-orbit-reconstruction} with polynomial
$\sum_r(-w)^r\mathcal L_r$. The restriction of the joint
particle eigenfunction just proved gives solutions of the same
equations with $\sum_r(-w)^rE_r$. These polynomials have
the same vacuum, constant and leading coefficients. Applying
Lemma~\ref{lem:wilson-orbit-uniqueness} gives $E_r(s;p)=\mathcal L_r(s;p)$
for every $r$. Taking ratios at two framings proves the stated
Wilson-loop comparison. The order-one exterior coefficient also
obeys \eqref{eq:wilson-fundamental-exact-factor}.
\end{proof}

The argument identifies the eigenvalues in the formal chamber.
Constructing an inverse map on arbitrary scalar solutions and imposing
real spectral quantization conditions are separate problems. It also implies that the energies at generic
framing are invariant under every permutation of the $s_i$, since
permuting the ordinary framing colors and the corresponding partitions
leaves the normalized full line unchanged.

The ancillary files give a second derivation of the particle orbit
equations using the Wronskian identity of Noumi and Sano
\cite[Theorem~1.2]{WilsonNoumiSano}. They also compare the two
noncentral coefficients in rank three with the joint chamber recursion
through $p^3$ over the rational function field in
$Q,t,s_1/s_3,s_2/s_3$. At $(Q,t)=(1/2,1/3)$ and $s=(5,11,29)$
both calculations agree with the normalized full-line fixed-point
sum through $p^8$. These checks are independent of the restriction
argument above.

%% file: sections/wilson-framing-boundary.tex
\paragraph{The separated-framing limit.}
A boundary calculation in rank two fixes the normalization independently.
At generic $Q,t$, take $s_2/s_1\to0$ coefficientwise in $p$. Then
\[
 \frac{E_1(s;p)}{s_1}\longrightarrow 1,\qquad
 \frac{\mathcal L_1(s;p)}{s_1}\longrightarrow 1,\qquad
 \frac{\mathcal W_1(s;p)}{s_1}\longrightarrow
 \frac{(pt/Q;p)_\infty(p/t;p)_\infty}
      {(p;p)_\infty(p/Q;p)_\infty}.
\]
For the particle computation, divide the eigenvalue equation by $s_1$.
The chamber recursion has nonzero diagonal gap $Q^{-n}-1$ at
nonzero relative exponent $n$ on this boundary, so its coefficients
are regular there. The surviving term of the equation is
\[
 \frac{\Theta_p(y/t)}{\Theta_p(y)}f(y/Q,p)
       =\left.\frac{E_1}{s_1}\right|_{s_2/s_1=0}f(y,p).
\]
Take the formal logarithm and the constant mode in $y$. The shift
preserves this mode, and the Jacobi product shows that the logarithm
of the theta ratio has zero constant mode. Indeed the factors that
depend only on $p$ cancel in the ratio, and every remaining logarithm
contains only strictly positive or only strictly negative powers of $y$.
This proves the first limit.

For the line computation keep the second rotation finite initially.
For fixed ordinary partitions, the tangent weights between two
different colors occur in symplectic pairs $b,Qq_2/b$. On separating
the framing weights one member tends to zero and the other to infinity.
Their two normalized hyperbolic Euler factors have product tending to
one, as follows from the factor $(Q_m-b)/(\sqrt{Q_m}(b-1))$ above.
The ordinary weight therefore splits into the two Abelian weights.
In the universal-sheaf insertion the second color has all weights
proportional to $s_2$, so its exterior determinant tends to one.
The normalized line reduces to the rank-one full line at $s_1$.
Its degree is one by \cite[\S5]{WilsonKim}, and the constant and
top coefficients give $1+s_1z$ even at finite rotation. For either
order of the two limits, there is no additional mixed pole. At fixed
degree, denominators involving both colors, after clearing the
framing monomial, have factors $1-(s_2/s_1)Q^i q_2^j$ and are
units at $(s_2/s_1,q_2-1)=(0,0)$. Denominators from a single
color are independent of $s_2/s_1$. Stationary regularity therefore
cancels any remaining factor $q_2-1$ before specialization to this
boundary. This proves the second limit. The third follows from
\eqref{eq:wilson-fundamental-exact-factor}.

%% file: sections/wilson-coupling-expansion.tex
\paragraph{The first framing-dependent correction in arbitrary rank.}
There is an independent comparison for the fundamental line in every
rank, at all instanton degrees. Keep the $s_i$ fixed and write
$\delta=\log(t/Q)$. Then $E_1$ and $\mathcal L_1$ both have expansion
\begin{equation}\label{eq:wilson-all-rank-curvature}
 e_1(s)+\delta^2\sum_{d\ge1}\frac{p^d}{(1-p^d)^2}
 \sum_{i<j}
 \frac{s_i s_j(s_i+s_j)(1-Q^{-d})^2}
 {(s_i-Q^{-d}s_j)(Q^{-d}s_i-s_j)}+O(\delta^3).
\end{equation}
In particular, the fundamental energy ratios agree modulo $\delta^3$
for any two regular framings with nonzero tree denominators.
We record the argument since it shows directly how the same pair of
colors enters the two calculations.

On the particle side the family of first energies is invariant under
$t\mapsto Q/t$ at fixed $s$. For each pair $i<j$, put $y=X_j/X_i$.
After stripping the leading character, the coefficients for shifting
$i$ and $j$ contain $\Theta_p(y/t)/\Theta_p(y)$ and
$\Theta_p(ty)/\Theta_p(y)$, respectively. Multiplication by a chamber
unit $G(y)$ conjugates these factors to those at $Q/t$ if
\[
 \frac{G(y/Q)}{G(y)}=\frac{\Theta_p(ty/Q)}{\Theta_p(y/t)} .
\]
The logarithm on the right has zero position-constant term by the
theta product. Divide its coefficient of $y^m$, $m\ne0$, by
$Q^{-m}-1$ to obtain $\log G$. The equation for the other shift
follows by replacing $y$ by $Qy$ and inverting. Taking the product
over all pairs gives the asserted conjugation. It therefore
suffices to compute the quadratic coefficient at $t=1$.

Write $a=s_i$, $b=s_j$, $v=Q^{-d}$. By
Proposition~\ref{prop:ers-laumon-linearized} the first variations of
the normalized wave in the modes $y^d$ and $(p/y)^d$ are
$A_+/(1-p^d)$ and $A_-/(1-p^d)$, where
\[
 A_+=\frac{(b-a)v}{(1-v)(b-va)},\qquad
 A_-=\frac{(a-b)v}{(1-v)(a-vb)} .
\]
The first variation of the two corresponding operator factors has
opposite signs and Fourier series
$\sum_{d\ge1}(y^d-(p/y)^d)/(1-p^d)$ for the shift of $i$.
At quadratic order only opposite root modes can give a constant.
For each pair and width $d$, the second-order term of the operator
on $1$ thus contributes $-(a+b)p^d/(1-p^d)^2$.
Indeed the second logarithmic derivative has zero constant term
and the remaining term is half the square of the first derivative.
The two shifts on the first wave correction add
$((a/v-bv)A_--(av-b/v)A_+)p^d/(1-p^d)^2$. Adding the two
expressions gives the summand in \eqref{eq:wilson-all-rank-curvature}.

For the bulk calculation put $q_1=Q^{-1}$, $q_2=e^\epsilon$, and
$u=e^\delta$. At $u=1$ all partition weights are one. Under bulk
division the multiplicities $n_{i,d}$ are independent with weights
$(1-p^d)p^{dn}$ for $n\ge0$. In the insertion one has
\[
 E_F=e_1(s)+\epsilon\sum_{i,d}s_i(1-q_1^d)n_{i,d}
       +O(\epsilon^2).
\]
Write $A$ and $B'$ for the first logarithmic derivatives in $\delta$
of the same-color and mixed-color weights at $\delta=0$. Then
\[
 \begin{aligned}
 A&=-\epsilon^{-1}\sum_{i,d}H_{n_{i,d}}+O(1),
       &&H_n=\sum_{h=1}^n h^{-1},\\
 B'&=\sum_{i,d}n_{i,d}\sum_{j\ne i}
 \left(\frac1{1-s_j/s_i}-\frac1{1-q_1^{-d}s_j/s_i}\right)
   +O(\epsilon).
 \end{aligned}
\]
For the first equality the singular factors are the arm-zero weights
$q_2^h$, $1\le h\le n_{i,d}$. For the second, mixed weights can
be specialized at $q_2=1$ at generic framing. The box-box part
of the mixed tangent character contains $1-q_2$ and disappears
there. The remaining weights pair as $y,q_1/y$, whose logarithmic
derivative is $(1-y)^{-1}-(1-y/q_1)^{-1}$. With
$y=q_1^{-c}s_j/s_i$, summing from column $c=0$ to $d-1$ telescopes.

If we retain only the same-color weights, the bulk expectation of
$E_F$ is $e_1(s)\mathcal W_1^{(1)}(1;p)$ by independence and
homogeneity. In rank one the normalized full-line polynomial is
$1-w$ at framing~$1$. Indeed it has degree one by
\cite[\S5]{WilsonKim}, constant term one, and leading term $-w$
since each box ratio has leading coefficient one at infinity.
Thus $\mathcal W_1^{(1)}(1;p)=\mathcal A_1$ by
\eqref{eq:wilson-fundamental-exact-factor}.

In the difference between the full bulk expectation and its same-color
part there is no linear term after the stationary limit. At quadratic
order the only survivor is the joint cumulant of $E_F,A,B'$.
This follows by differentiating the normalized expectation twice.
The terms containing two mixed first derivatives or one second
mixed derivative have a factor $O(\epsilon)$ from the nonconstant
part of $E_F$, and all their mixed weights are regular. The two
orderings of $A,B'$ cancel the Taylor factorial. Independence leaves
only a single multiplicity in each surviving cumulant. For a geometric
multiplicity with parameter $z=p^d$ we have
\[
 \operatorname{Cum}(n,n,H_n)
  =(z\partial_z)^2\bigl(-\log(1-z)\bigr)=\frac{z}{(1-z)^2}.
\]
Consequently each ordered pair contributes this last factor times
$-s_i(1-v)((1-s_j/s_i)^{-1}-(1-s_j/(v s_i))^{-1})$ with
$v=q_1^d$. Summing the two orientations gives the rational function
in \eqref{eq:wilson-all-rank-curvature}. Dividing by $\mathcal A_1$,
whose value at $\delta=0$ is one, gives the asserted full-line
coefficient. All differentiations commute with the stationary limit
here. At fixed degree the finite-rotation bulk coefficients and their
quotients by the vacuum series are Laurent polynomials in $u$, with
denominators independent of $u$. Stationary regularity at generic
$u$ therefore removes their negative powers of $\epsilon$
identically in $u$.

%% file: sections/wilson-rank-two-checks.tex
\paragraph{The new framing poles in rank two.}
By homogeneity take $(s_1,s_2)=(a,1)$. Write $E(a;p)=E_1((a,1);p)$
and $\mathcal L(a;p)=\mathcal L_1((a,1);p)$. For every $l\ge1$, the
first coefficient at which the resonance $a=Q^l$ can occur has the same
principal part on the two sides. More precisely, with
$(x;Q)_l=\prod_{j=0}^{l-1}(1-xQ^j)$, we have
\begin{equation}\label{eq:wilson-rank-two-leading-residue}
 \mathop{\rm Res}_{a=Q^l}[p^l]E(a;p)
  =\mathop{\rm Res}_{a=Q^l}[p^l]\mathcal L(a;p)
  =\frac{1}{1-Q^{-l}}
       \left(\frac{(t;Q)_l(Q/t;Q)_l}{(Q;Q)_{l-1}^{\,2}}\right)^2 .
\end{equation}
The mirror pole at $Q^{-l}$ follows by interchanging the two framings.
Here $Q$ and $t$ are generic. On the line side we take the stationary
limit of the normalized series as in
Proposition~\ref{prop:wilson-stationary-moments}. The calculation of its
framing residue below only uses the coefficient of $(q_2-1)^0$ of
the finite-rotation quotient.

To see the resonance on the particle side put $h^2=p$ and
$X_2/X_1=hY$. Multiply the chamber equation by
$\vartheta_p(hY)$, with the multiplicative Jacobi series normalized to
$\sum_j(-1)^j h^{j^2}Y^j$. In the basis of integer powers of $Y$, the
entry from column $m$ to row $m+j$ of the resulting eigenvalue equation
is
\[
 (-1)^j h^{j^2}\bigl(aQ^{-m}t^{-j}+Q^m t^j-E\bigr).
\]
At $a=Q^l$ the modes $0,l$ have the same unperturbed energy $a+1$.
All other diagonal entries are units locally at this energy. Eliminating
these other modes by formal inversion gives a matrix of size two.
Only finitely many paths contribute in each power of $h$. Each
off-diagonal entry starts at order $h^l$, since an increment $j$ costs
$j^2\ge |j|$. At the first possible order the path from $0$ to $l$
uses $l$ successive steps of size one. The reverse path has the same
weight at the resonance under $m\mapsto l-m$. Up to the common sign,
the leading entry there is
\[
 \frac{\prod_{m=0}^{l-1}(Q^{l-m}/t+Q^m t-Q^l-1)}
      {\prod_{m=1}^{l-1}(Q^{l-m}+Q^m-Q^l-1)} .
\]
Solving the determinant at the branch through $E=a+1$ divides its
square by the energy difference
$(1-Q^{-l})(a-Q^l)$. Factoring each term in the product gives
\eqref{eq:wilson-rank-two-leading-residue}.

On the line side use $q_1=Q^{-1}$, $u=t/Q$ and
$\epsilon=q_2-1$. A tangent factor for weight $w$ is
$(w-u)/(w-1)$, with the common multiplier $u^{-2d}$ in size $d$.
At total size $d<l$ no mixed tangent weight specializes to one at
$\epsilon=0$, $a=Q^l$. Indeed, the horizontal index of any box
runs from zero to $d-1$ in the tangent character. If both colors
occur then the largest horizontal index is at most $d-2$.
For $d=l$ the only possible mixed zero comes from a single row of
length $l$ in the first color. Its mixed weights are
$a^{-1}Q^j$ and $aQ^{-1-j}q_2$ for $0\le j<l$. Its same-color
weights are $Q^{-1-j}$ and $Q^j q_2$ in the same range. These lists
also show directly that the other assignment of the long row is regular
at $a=Q^l$. All lower-order terms coming from the division by the bulk
series and the Abelian factor in
\eqref{eq:wilson-fundamental-exact-factor} are regular there. The
difference between the first-color row insertion and the empty insertion
is $\epsilon a(1-Q^{-l})$. It cancels the single second-rotation pole
of this row. The remaining mixed pole is simple. Its residue is
\[
 Q^{2l}(1-Q^{-l})u^{-2l}(1-u)^2
 \left(\prod_{\substack{-l\le n\le l-1\\n\ne0}}
                  \frac{Q^n-u}{Q^n-1}\right)^2 .
\]
Substitution of $u=t/Q$ gives exactly
\eqref{eq:wilson-rank-two-leading-residue}.

\paragraph{Repeated resonances.}
The two-mode calculation also bounds the possible poles of the spectral
coefficients to all orders. At $a=Q^l$, the pole order of $[p^d]E$
is at most $2\lfloor d/l\rfloor-1$ for $d\ge l$. It is regular
there for $d<l$. To prove the bound, denote the two diagonal entries of
the matrix after elimination by $D_0,D_l$. They are series in $p$ since
a closed path has even total cost. Reflection about $l/2$ at $a=Q^l$
interchanges these entries for every $E$. Solve $D_0=0$ alone for its
regular branch $E_*(a,p)=a+1+O(p)$, using
$\partial_E D_0=-1$ at $p=0$. Consequently
$D_l(E_*)$ is $a-Q^l$ times a unit. Put $w=E-E_*$ and $\delta=a-Q^l$.
The determinant equation has the form
\[
 w\bigl(\delta b+w c(w)\bigr)=p^l d(w)
\]
where all coefficients are regular in $(\delta,p)$ and $b$ is a unit.
The product of the two off-diagonal entries is a multiple of $p^l$
since their paths have the parity of $l$. Introduce an auxiliary
variable in place of the explicit factor $p^l$ and apply Lagrange
inversion in that variable. Its coefficient of degree $n\ge1$ is
\[
 \frac1n [w^{n-1}]\frac{d(w)^n}{(\delta b+w c(w))^n}.
\]
It has a pole of order at most $2n-1$. Restoring $p^l$ proves the bound.
Interchanging the two framings gives the reciprocal bound. The
nonresonant diagonal denominators show that no other finite nonzero
framing poles occur. The spectral normalization at $a=0$ is also
explicit. There the equation has just one shift and its coefficient
is $\vartheta_p(thY)/\vartheta_p(hY)$. The logarithm of this ratio has
zero $Y$-constant term by the Jacobi product. The shift of the normalized
wave likewise has zero constant term after taking its logarithmic
difference. Thus $E(0;p)=1$. The decoupled full line has the same normalization by
the rank-one comparison. The framing symmetry
$E(a;p)=aE(a^{-1};p)$, and likewise for the full line, controls the
behavior at infinity.

A comparison based only on these partial fractions would also require
the principal parts at the repeated resonances and control of any
extraneous Wilson poles.
Equation~\eqref{eq:wilson-rank-two-leading-residue}
settles the two newly appearing poles at every degree.

An independent calculation in the ancillary files compares the full
fundamental line with the particle energy through $p^7$ over
$\mathbb Q(Q,t,s_1/s_2)$, including the repeated resonances. It uses
the Jacobi equation on the particle side and stationary localization
at fixed points on the line side.

%% file: sections/rep-daha-3.tex
\subsection{The spherical Ruijsenaars operators and their ordered spectral lift}
\label{sec:daha-ers}
Here we set $\omega=0$ in the DELL current and keep $p$ formal,
with $Q=q_s$ and independent generic $Q,t$. In rank $N$ the
normalized current of Theorem~\ref{thm:dell-hall-current} becomes
a degree-$N$ polynomial in the spectral parameter. Its coefficients
act on symmetric Laurent polynomials in the positions. To obtain
commuting linear factors we work on the ordered spectral module of
Section~\ref{dbr:section}.

\subsubsection{Two particles and the two representations}
On symmetric Laurent polynomials in $X_1,X_2$ completed in $p$ the elementary
operators in~\eqref{eq:quantum-ers-family} are
\[
 \mathsf D_1(p)=\frac{\Theta_p(tu)}{\Theta_p(u)}T_1+
                 \frac{\Theta_p(t/u)}{\Theta_p(1/u)}T_2,\qquad
 \mathsf D_2(p)=tT_1T_2,\qquad u=X_1/X_2 .
\]
The first expression belongs coefficientwise to the spherical
DAHA of Section~\ref{low:5}. Indeed, strip off the factor
$(1-tu)/(1-u)$ in the first term and its partner at $1/u$ in
the second. The remaining multipliers are Laurent polynomials at
each order in $p$. For example, the factors of order $p$ are
$(1-t)u+(1-t^{-1})u^{-1}$ and its transform under $u\mapsto 1/u$.
To insert $X_i^m$ at shift $i$, commute $\mathsf D_1(0)$ on the
right with $X_1^m+X_2^m$ and divide by $Q^m-1$ for $m\ne0$.
Global symmetric multiplication supplies the complementary powers.
Proposition~\ref{rep:spherical} below gives this construction in every
rank and identifies the closed image of the level-$(0,0)$ toroidal
currents with the entire completed spherical algebra.

On the spectral side let $A'_1,A'_2$ be these same spherical
elements in the ordinary spectral presentation of
Section~\ref{sec:dell-bernstein}. Write $b=y_1-ty_2$,
$\pi_1=((1+t)(y_1-y_2))^{-1}(1-s_1)$ and $\pi_0=1-b\pi_1$.
The first ordered spectral letter is represented by
\[
 \mathsf W_1=(1,b)\frac{1}{1+t}
 \begin{pmatrix}
  tA'_1 & t(A'_1)^2-(1+t)^2A'_2\\
  1&A'_1
 \end{pmatrix}
 \binom{\pi_0}{\pi_1},\qquad
 \mathsf W_2=A'_1\pi_0+bA'_1\pi_1-\mathsf W_1 .
\]
The two operators commute. Their sum restricts to $A'_1$ on the
symmetric column and their product is $y_1y_2$. The same matrix
cannot simply be evaluated on the ordinary position vacuum. In
particular,~\eqref{eq:ers-empty-partition-energy} shows that this
vacuum has a moving first eigenvalue and a fixed second eigenvalue.

\subsubsection{Specialization of the mixed relations in every rank}
Only the terms with $n_i=0,1$ survive in~\eqref{eq:qup-dell-current}
at $\omega=0$. The zero mode becomes one. A pair of selected
indices supplies a factor $t$, and selecting only $i$ in a pair
supplies $\Theta_p(tX_i/X_j)/\Theta_p(X_i/X_j)$. Thus the current
in Theorem~\ref{thm:dell-spherical-current} specializes to
\begin{equation}\label{eq:daha-ers-spherical}
 \left.\prod_{i=1}^N(1-z\mathsf Y_i)\right|_{\rm sym}
 \ \longleftrightarrow\
 \sum_{r=0}^N(-z)^r\mathsf D_r(p),\qquad \mathsf D_0(p)=1 .
\end{equation}
The arrow denotes equality of the corresponding spherical elements
under the spectral and position presentations. On the left, the
finite section gives $\mathsf W_i=bM_i(A')\pi$ with $M_i$ the
matrix of multiplication by $y_i$ over symmetric functions.
Here $J=1$ and $A'_r$ is the spectral representative of
$\mathsf D_r(p)$. The left side therefore acts by the polynomial
with coefficients $A'_r$ on the symmetric spectral column.
To retain the negative logarithmic modes one extracts them before
setting $\omega=0$. For instance, the first inverse power sum
then acts in positions by $\mathsf D_{N-1}(p)\mathsf D_N(p)^{-1}$,
since $e_{N-1}(\mathsf Y)/e_N(\mathsf Y)=\sum_i\mathsf Y_i^{-1}$.

On the ordered module the cyclic identities~\eqref{dbr:recon}
specialize at $\omega=0$ because the determinant is invertible.
At $p=0$ as well, the $\mathsf W_i$ are multiplication by $y_i$
and $\delta=0$. The symmetric restrictions are independent of
the chosen section. The next result explains why the ordered
factorization cannot be transferred directly to the ordinary
Laurent position module.

\subsubsection{The obstruction on the Laurent polynomial vacuum}
Write $[N]_t=(1-t^N)/(1-t)$ and put
\begin{equation}\label{eq:daha-ers-vacuum}
 b_N=\frac{(1-t)^2}{t}[N]_t[N-1]_t\,\frac{Q-t}{1-Qt^{N-1}}.
\end{equation}
\begin{proposition}\label{prop:daha-ers-vacuum}
In every rank $N\ge2$ the empty-partition energy satisfies
$E_{1,0}(p)=[N]_t+p b_N+O(p^2)$. On the Laurent polynomial
module of Section~\ref{low:5} completed in $p$, no commuting
operators $\mathsf Y_i(p)=Y_i+O(p)$ satisfy both the second
Bernstein relations and the spherical prescriptions
$e_r(\mathsf Y(p))|_{\rm sym}=\mathsf D_r(p)$ for $r=1,N$.
This already fails modulo $p^2$. The finite Hecke operators $L_i$
may vary if they act by $t$ on the symmetric subspace.
\end{proposition}
\begin{proof}
Let $S=[N]_t$, $F=(\sum_i X_i)(\sum_i X_i^{-1})$ and
$a_i=\prod_{j\ne i}(tX_i-X_j)/(X_i-X_j)$. Partial fractions of
$\prod_j(tu-X_j)/(u-X_j)$ at zero and infinity give
\[
 \sum_i a_i=S,\qquad \sum_i a_i X_i=t^{N-1}\sum_i X_i,\qquad
 \sum_i a_i/X_i=\sum_i 1/X_i .
\]
Using the relative theta correction above, set
$a=(1-t)^2S/t$ and $d=(Q-1)t^{N-1}+Q^{-1}-1$. Then
\[
 \mathsf D_{1,1}1=a(1-F),\qquad
 \mathsf D_{1,0}F=(S+d)F+(Q-1)(Q^{-1}-1)S .
\]
In particular $[X_1/X_2]\mathsf D_{1,1}1=-a\ne0$ for generic
$t$. Even the image of $1$ requires Laurent polynomials.
The two identities give the eigenvector $\psi=1+p(a/d)F$ modulo $p^2$
with eigenvalue $S+p\,a(1-(1-Q)S/(1-Qt^{N-1}))=S+p b_N$.
The total shift fixes $\psi$.

On the full Laurent module the kernel of $\sum_i Y_i-S$ is the
constant line. Indeed at $t=1$ the eigenvalues on monomials $X^\nu$
are $\sum_i Q^{\nu_i}-N$, nonzero for $\nu\ne0$. For any finite
monomial support containing $1$ the nonconstant columns therefore
remain independent over $\mathbb C(Q,t)$ by a nonzero minor.
By commutativity, the coefficient of $p$ in
$\mathsf Y_i(p)\psi-t^{N-i}\psi$ lies in this kernel.
Thus $\mathsf Y_i(p)\psi=y_i(p)\psi\bmod p^2$ with scalar $y_i(p)$.
Since $L_i\psi=t\psi$, the second Bernstein relation
$L_i\mathsf Y_{i+1}(p)L_i=t\mathsf Y_i(p)$ forces
$y_i(p)=t y_{i+1}(p)$.
Since $\prod_i y_i(p)=t^{\binom N2}$ and $y_N(0)=1$, these
values are fixed modulo $p^2$. This contradicts $b_N\ne0$.
\end{proof}

\paragraph{The first variation of the remaining integrals.}
In fact
\begin{equation}\label{eq:daha-ers-first-variation}
 [p]E_{r,0}(p)=b_N e_{r-1}(t,t^2,\ldots,t^{N-2}),\qquad
 1\le r\le N .
\end{equation}
For $N=2$ the list is empty, giving~\eqref{eq:ers-empty-partition-energy}.
For $N=3$ the three variations are $(b_3,t b_3,0)$.
To prove the formula write $a_I$ for the coefficient of $T_I$ in
$\mathsf D_r(0)$. Then
\[
 \mathsf D_{r,1}1=\sum_{|I|=r}a_I
 \sum_{i\in I,\,j\notin I}
 \left((1-t)X_i/X_j+(1-t^{-1})X_j/X_i\right).
\]
After multiplication by the Vandermonde this is an alternating
sum of monomials whose exponents differ from a permutation of
the staircase by a root. Sorting and dropping repeated exponents
leaves the staircase and $(N,N-2,\ldots,1,-1)$, with the middle
list empty for $N=2$. Thus $\mathsf D_{r,1}1$ lies in the span
of $1,F$. Expand for $X_1\gg\cdots\gg X_N$. The constant term
of $a_I$ is $\prod_{i\in I}t^{N-i}$, and only the pair $(1,N)$
or $(N,1)$ can contribute to the coefficient of $X_1/X_N$.
This coefficient is the one for $r=1$ times
$e_{r-1}(t,\ldots,t^{N-2})$. At $X_i=t^{N-i}$ only the initial
subset $\{1,\ldots,r\}$ survives, giving the value
\[
 e_r(t^{N-1},\ldots,1)(1-t)[r]_t[N-r]_t(t-t^{-N}).
\]
Here $[0]_t=0$. The elementary product identity
\[
 e_r(t^{N-1},\ldots,1)[r]_t[N-r]_t
 =[N]_t[N-1]_t e_{r-1}(t,\ldots,t^{N-2})
\]
gives the same proportionality for the constant part.
Projection to the constant Macdonald line proves
\eqref{eq:daha-ers-first-variation}.

\subsubsection{The affine Hecke module generated by the vacuum}
At a generic formal point we can determine the size of the ordered
module required by~\eqref{eq:daha-ers-spherical}. Let the unordered
spectral roots $y_i(p)$ be given by
\[
 \prod_i(1-z y_i(p))=\sum_{r=0}^N(-z)^r E_{r,0}(p),\qquad
 y_i(0)=t^{N-i},\qquad E_{0,0}=1 .
\]
The initial roots are distinct. By~\eqref{eq:daha-ers-first-variation}
the first variation of the polynomial is
$-z b_N\prod_{j=1}^{N-2}(1-zt^j)$. Only the two outer roots
move to this order. For $N\ge4$ this leaves at least one interior
ratio undetermined at higher orders.

\begin{lemma}\label{lem:daha-ers-vacuum-separation}
For generic $Q,t$ no two distinct spectral roots have ratio $t$
over $\mathbb C(Q,t)((p))$.
\end{lemma}
\begin{proof}
Write $Q=\exp(\hbar)$, take a primitive $N$th root of unity $\zeta$
and set $\xi=(1,\zeta,\ldots,\zeta^{N-1})$. We first prove regularity
of every energy coefficient at $\hbar=0$ and the specialization
\begin{equation}\label{eq:daha-ers-polygon}
 E_{r,0}(p)\big|_{\hbar=0}=
 t^{\binom r2}\sum_{|I|=r}
 \prod_{i\in I,\,j\notin I}
 \frac{\Theta_p(t\xi_i/\xi_j)}{\Theta_p(\xi_i/\xi_j)} .
\end{equation}
Write the symmetric vacuum as $\exp(F/\hbar)$ with $F=O(p)$,
homogeneous of total degree zero. By scalar normalization arrange
that each $F_m=[p^m]F$ has zero constant monomial. In the equation
for $\mathsf D_1(p)$ divided by the wave, the term involving $F_m$
is $\hbar^{-1}(\mathsf D_{1,0}-[N]_t)F_m$. All lower terms are
regular in $\hbar$ by induction because $T_i-1$ supplies a factor
of $\hbar$. They are symmetric Laurent polynomials of finite support
at each $p$ order. Indeed the relative theta coefficients are Laurent
polynomials, and residues from the ordinary diagonal poles cancel
in pairs by symmetry.

Use a finite dominance lower set of total degree zero containing
this support and the constant. Modulo constants the limiting
diagonal entries of the triangular linear operator are
$\sum_i\nu_i t^{N-i}$ for nonzero dominant $\nu$ in this set.
These entries do not vanish over $\mathbb C(t)$. Inversion modulo
constants proves regularity of $F_m$ and then of the energy at each
step. Commutativity and the simple initial vacuum give the same
wave for all $r$. At $\xi$, cyclic permutation is simultaneous
rescaling. Thus all logarithmic partial derivatives of each $F_m$
are equal there, and their sum vanishes by homogeneity. The ratio
of each shifted wave to the wave tends to one there as $\hbar$
tends to zero. This proves~\eqref{eq:daha-ers-polygon}.

If a ratio were $t$, the symmetric polynomial
$\prod_{i\ne j}(y_i-t y_j)$ in the energies would vanish also
on~\eqref{eq:daha-ers-polygon}. The right sides are holomorphic
for $|p|<1$ and $t\ne0$, so an identically vanishing Taylor
series would give zero also at $t=p\ne0$. At this specialization
$\Theta_p(pu)=-u^{-1}\Theta_p(u)$ makes each product over the
cut $I,I^c$ equal to
$(-1)^{r(N-r)}(\prod_i\xi_i)^r/\prod_{i\in I}\xi_i^N=1$.
Hence $E_{r,0}=\binom Nr p^{r(r-1)/2}$. Setting $z=p^{-j}u$
for $0\le j<N$ leaves just the terms $r=j,j+1$ at lowest order.
The nonzero root of the reduced polynomial is simple. The leading
terms of the spectral roots are therefore
$p^j(N-j)/(j+1)$. Only neighbors could have ratio $p$, and their
leading constants differ. This is a contradiction.
\end{proof}

\begin{theorem}\label{thm:daha-vacuum-dimension}
Over $\mathbb C(Q,t)((p))$, let a nonzero vector $\psi$
have finite Hecke character $t$ and elementary central character
$e_r(\mathsf Y)\psi=E_{r,0}(p)\psi$ for every $r$ in a representation
of the affine Hecke algebra on $L_i,\mathsf Y_j^{\pm1}$. Its cyclic
module has dimension $N!$, with a one-dimensional joint weight space
for each ordering of the spectral roots. The conclusion also holds
over the generic formal fraction field in $p,\omega$ for the elementary
data extracted from the normalized DELL vacuum current.
\end{theorem}
\begin{proof}
The Bernstein relations move the $L_i$ to the right. Thus the cyclic
module is spanned by $f(\mathsf Y)\psi$ with $f$ Laurent, and the
central character fixes the unordered roots. The commutative algebra
of this fiber is a product of $N!$ copies of the field since the roots
are distinct and nonzero. Each ordered weight therefore has dimension
at most one. At least one occurs. The affine Hecke intertwiners
\[
 (\mathsf Y_i-\mathsf Y_{i+1})L_i+(1-t)\mathsf Y_i
\]
exchange adjacent weights and their squares act by
$(y_i-ty_{i+1})(y_{i+1}-ty_i)$ on any ordered tuple.
Lemma~\ref{lem:daha-ers-vacuum-separation} makes them invertible.
Consequently every ordering occurs.

For DELL the symmetric Laurent vacuum deforming $1$ exists formally
by successive inversion of the first Macdonald operator minus its
vacuum eigenvalue modulo constants. Indeed the alternating numerator
cancels the ordinary Vandermonde on symmetric inputs, and the
remaining theta corrections and the normalized inverse have finite
Laurent support at each bidegree. The normalized modes commute, so
the resulting line is joint. Apply Lemma~\ref{dbr:log}, formula~\eqref{dbr:loglaw},
to the scalar normalized current on this line to extract the elementary
spectral data. Theorem~\ref{thm:dell-spherical-current} establishes
membership of the operator current in the completed spherical algebra. The polynomial testing
the ratios specializes at $\omega=0$ to the nonzero one just proved.
The roots lift from the distinct initial values $t^{N-i}$, and the
same intertwiner argument applies.
\end{proof}

For $N=2$ this gives both orders of a pair of roots, and for $N=3$
all six orders. The dimension concerns a cyclic module of the
spectral affine Hecke algebra. The symmetric vacuum itself remains
a single joint line. The theorem assumes such a vector in an
ordered representation over the fraction field. It supplies
neither a regular lift on the position module of
Proposition~\ref{prop:daha-ers-vacuum} nor a count of the copies
of that character in a larger representation. We next identify
the spherical particle action
using the toroidal currents and the evaluation pairing.

%% file: sections/rep-pairing.tex
\subsection{The ordinary particle module and the spherical image}\label{rep:3}
\begingroup
\newcommand{\K}{\mathbb K}
\newcommand{\eD}{\mathsf D}
\newcommand{\Hh}{\mathcal H}
\newcommand{\Th}{\Theta_\omega}
We now realize the elliptic Ruijsenaars shifts in the second module
of the algebra used in Section~\ref{rep:2}. For the comparison alone
we denote the position elliptic parameter $p$ of this oval by $\omega$,
the name of the surviving parameter of oval 2. The two boundary
specializations are taken in separate copies of the double-elliptic
family. We retain $Q,t,\theta,\Theta_\omega,c_m,a^\pm$ and the
formal coefficient field $\mathbb K=\mathbb C(Q,t)$ of
Section~\ref{rep:2}. Thus $Q=q_s$ and $\theta(v)$ here is
$\Theta_p(v)$ of \eqref{eq:quantum-ers-family} at $p=\omega$.
The series convention $\Theta_\omega(v)=(\omega;\omega)_\infty
\theta(v)$ of oval~2 differs by a scalar that cancels in the ratios.

Put $h_\pm(v)=\theta(t^{\pm1}v)/\theta(v)$ and
$P_i^\pm(X)=\prod_{j\ne i}h_\pm(X_i/X_j)$.
Here $P_i^\pm$ are coefficient functions, distinguished from the waves $P_\mu$.
Use left operators on
$\K[X_1^{\pm1},\ldots,X_N^{\pm1}]^{S_N}[[\omega]]$ with
$T_iX_i=QX_iT_i$. For $m\ne0$ put
\[
 \rho_3(\alpha_m)=c_m\sum_i X_i^m,\qquad
 \kappa_m=m(1-Q^m)c_m .
\]
We label the two currents by the Cartan commutators in
\cite[(2.16)--(2.17)]{RepKO}. With the normalizations of
Section~\ref{rep:2} the formulas are
\begin{equation}\label{rp:edim:eq:forward}
 \begin{aligned}
 \rho_3(x^-(w))&=a^-\sum_i P_i^+(X)\delta(X_i/w)\,T_i,\\
 [\rho_3(\alpha_m),\rho_3(x^-(w))]
     &=+\frac{\kappa_m}{m}w^m\rho_3(x^-(w)),
 \end{aligned}
\end{equation}
\begin{equation}\label{rp:edim:eq:backward}
 \begin{aligned}
 \rho_3(x^+(w))&=a^+\sum_i P_i^-(X)\delta(X_i/(Qw))\,T_i^{-1},\\
 [\rho_3(\alpha_m),\rho_3(x^+(w))]
     &=-\frac{\kappa_m}{m}w^m\rho_3(x^+(w)).
 \end{aligned}
\end{equation}
Indeed $[X_i^m,T_i^{\pm1}]=(1-Q^{\pm m})X_i^m T_i^{\pm1}$.
The two delta functions replace $X_i^m$ by $w^m$ and $Q^m w^m$,
respectively. This explains the change from the assignments in
\cite[Theorem~3.10, (3.39)--(3.41)]{RepKO}. With the Cartan
modes above the forward shift has the positive commutator of
$x^-$, while the backward shift has the negative commutator of $x^+$.
In particular $\rho_3(x^-_0)=a^-\eD_1(\omega)$.
At each elliptic order the only possible poles on the torus are simple
diagonal poles. Paired summands have opposite residues on symmetric
functions. This proves preservation of the stated space.

\begin{theorem}\label{rep:pairing}
Equations \eqref{rp:edim:eq:forward}--\eqref{rp:edim:eq:backward} give a representation
of the same level-zero algebra as \eqref{rp:edim:eq:ket}. Set
\[
 g_\mu=t^{-\sum_i(i-1)\mu_i}
 \prod_{i<j}\prod_{d=0}^{\mu_i-\mu_j-1}
 \frac{\theta(t^{j-i}Q^d)}{\theta(t^{j-i+1}Q^d)},\qquad
 \langle P_\mu,f\rangle=\frac{f(V)}{g_\mu}.
\]
In this nondegenerate pairing $p_m$ is self-adjoint across the two
spaces and $x^+/a^+$ is adjoint to $x^-/a^-$, in either direction.
\end{theorem}
\begin{proof}
For allowed edges the single gauge satisfies
\[
 P_i^\pm(V)\,g_{\mu\pm e_i}/g_\mu=A_i^\pm .
\]
Indeed $h_-(v)=t^{-1}h_+(1/v)$ and $R(v)=R(1/(Qv))$.
For a pair $j<i$ an upward move contributes
$t^{-1}h_+(V_i/V_j)h_+(V_j/(QV_i))=R(V_i/V_j)$.
For $i<j$ it contributes one. The downward move interchanges these
roles. Forbidden edges have zero coefficient on both sides.
These formulas give adjointness. Density proves nondegeneracy on
functions, and interpolation on finite sets of weights proves it on
waves, order by order.

Let $\tau$ be the continuous linear map reversing products,
fixing the $\alpha_m$ and exchanging $x^+(z)/a^+$ with $x^-(z)/a^-$.
We check all of \cite[(2.14)--(2.22)]{RepKO} in the level-$(0,0)$
quotient used here. The central elements $\gamma^{\pm1/2}$ and
$\psi_0^\pm$ are fixed at one, so $p^*=p=\omega$ in that notation.
Thus (2.14) is preserved, (2.15) says that the Cartan modes commute,
and $\tau$ fixes both currents $\psi^\pm(z)$. Reversing a commutator
changes its sign, interchanging (2.16) and (2.17). In (2.18) the two
root rescalings cancel. The result is the same mixed relation with
$z,w$ exchanged, since
$\delta(z/w)\psi^\pm(z)=\delta(z/w)\psi^\pm(w)$.

For (2.19)--(2.22) write $v=w/z$ and use
$G^+(v)=-v^3G^-(v^{-1})$ and
$g(v;\omega)$ of \cite[(2.23)]{RepKO}. With the roots divided by
$a^\pm$ and all terms on the left, reversal carries (2.19) to
(2.20) times the unit $-g(v;\omega)g(v^{-1};\omega)$.
In the cubic relation the factor
$w/u+w/z-z/w-u/w$ is unchanged by interchanging $z$ and $u$.
Reindexing the symmetrization by reversing each word carries (2.21)
to (2.22) times the product of $g(v;\omega)g(v^{-1};\omega)$
over the three unordered pairs, with $v$ their respective ratios.
These factors are units in the $\omega$-adic topology.
Since $\tau^2=1$, the converse relations follow as well.
Adjointness now transfers the full presentation.
\end{proof}

\subsubsection{Higher Hamiltonians and the formal spherical image}\label{rep:image}
Let $T_I=\prod_{i\in I}T_i$ and take the normalization of \eqref{eq:quantum-ers-family},
\[
 \eD_r(\omega)=t^{\binom r2}
 \sum_{|I|=r}\prod_{i\in I,\ j\notin I} h_+(X_i/X_j)\ T_I .
\]
\begin{proposition}\label{rep:strip-pairing}
Under the pairing of Theorem~\ref{rep:pairing}, the operator adjoint to $\eD_r(\omega)$
is the strip sum in \eqref{rp:edim:eq:strip} with the factors $b$ removed.
The adjoint to $B_r(z)$ is
\[
 t^{\binom r2}\sum_{|I|=r}
 \prod_{i\in I,\ j\notin I}h_+(X_i/X_j)
 \prod_{i\in I}b(zX_i)\ T_I .
\]
\end{proposition}
\begin{proof}
For an allowed strip with $r$ rows, the pair computation in the proof of Theorem~\ref{rep:pairing} gives
\[
 t^{\binom r2}
 \prod_{i\in I,\ j\notin I}h_+(V_i/V_j)
 \frac{g_{\mu+e_I}}{g_\mu}
 =\prod_{j<i,\ j\notin I,\ i\in I} R(V_i/V_j).
\]
Every pair inside $I$ leaves its gap unchanged and contributes $t^{-1}$
to the gauge ratio, canceling the prefactor. Every forbidden strip
separates a tied adjacent pair in the forbidden direction. Its
coefficient vanishes on both sides. Equation \eqref{rp:edim:eq:strip} concludes
the proof.
\end{proof}
In particular $B_r(z)$ commute among themselves at fixed $z$.
Indeed the dressed shifts $b(zX_i)T_i$ are obtained by the same change
of basis for every $r$. On the lattice the extra factor of the gauge is
$\prod_i\prod_{j=0}^{\mu_i-1} b(zt^{N-i}Q^j)$, where negative upper
ranges are interpreted by the inverse product from $\mu_i$ to $-1$.
This assertion gives no equality with multiplication by $e_r(x)$.

\begin{proposition}\label{rep:spherical}
The $\omega$-adically closed image of $\rho_3$ equals the formal
extension of the spherical type-$A$ DAHA in its usual Laurent polynomial
representation. It contains every $\eD_r(\omega)$. Transposition in
the pairing of Theorem~\ref{rep:pairing} identifies the closed image of $\rho_2$
with the opposite algebra of this image.
\end{proposition}
\begin{proof}
At $\omega=0$ the Cartan supplies all Laurent power sums.
The two root zero modes give the first Macdonald operator and its
inverted-shift counterpart, up to units. These generate the spherical
algebra together with the power sums. Indeed use the elliptic Hall
surjection \cite[Thm.~2]{RepS}, rotating the axes so that $u_{0,m}$
maps to multiplication. The generators $u_{\pm1,d}$ are obtained
from $u_{\pm1,0}$ by commutators with $u_{0,d}$ for $d\ne0$
\cite[\S1, (1.10)]{RepSV}. The root modes also lie in this algebra by
their Cartan commutators.

For either sign, $P_i^\pm(\omega)/P_i^\pm(0)$ and its inverse
have Laurent polynomial coefficients symmetric in the other variables.
Each coefficient is a sum of powers of $X_i$ times symmetric Laurent
polynomials in all variables. Thus the elliptic modes are combinations
of the trigonometric modes with multiplication on the left, and conversely.
For $r$ shifts the analogous ratio is separately symmetric in $I$ and
$I^c$. Generate it by global power sums and $\sum_{i\in I}X_i^m$.
The latter factor is inserted by commuting on the right with the global
power sum and dividing by $Q^m-1$. Starting with $\eD_r(0)$ gives the claim
for the higher Hamiltonians.

On the two images the adjoint map reverses multiplication and exchanges
the normalized root generators. The pairing stays nondegenerate modulo
$\omega$. Thus an operator maps its space into $\omega^k$ times that
space precisely when its adjoint does, by testing the first nonzero
coefficient in the pairing. Transposition therefore extends in both
directions to the closures.
\end{proof}

\subsubsection{An independent check of the current relations}
We give details for \eqref{rp:edim:eq:ket} to fix expansion conventions.
First allow arbitrary integral weights, with no dominance condition.
All denominators involving different indices are regular for generic
$Q,t$. The vanishing on the walls makes the dominant span invariant.
Set $\kappa_m=(1-Q^m)(1-t^{-m})(1-(t/Q)^m)$ and write
\[
 G^\pm(s)=\prod_{a\in\{Q,t^{-1},t/Q\}}(1-a^{\pm1}s),\quad
 g(s)=\exp\!\sum_{m>0}\frac{\kappa_m\omega^m s^m}{m(1-\omega^m)} .
\]
\paragraph{Cartan and mixed commutators.}
The power sums in Proposition~\ref{rp:edim:prop:root} give the relations
$[\alpha_m,x^\pm(w)]=\mp\kappa_m w^m x^\pm(w)/m$.
In the mixed commutator, moves at distinct indices cancel by comparing
their single shared pair. At the same index the two possible orders give
$[x^+(z),x^-(w)]/(a^+a^-)$ as the product of $\delta(z/w)$ with
\[
 \sum_i\left[
 \delta(V_i/(Qw))\prod_{j\ne i}R(V_i/(QV_j))
 -\delta(V_i/w)\prod_{j\ne i}R(V_i/V_j)
 \right].
\]
Indeed $R(s)=R(1/(Qs))$. The difference of the two expansions
of $\prod_jR(w/V_j)$ equals this sum times
$\theta(Q/t)\theta(t)/((\omega;\omega)_\infty^2\theta(Q))$.
To see this, subtract the simple pole terms in $w$ order by order in
$\omega$. The only finite nonzero poles of each coefficient are at
$V_i$ and $V_i/Q$. The remaining Laurent polynomial has identical
expansions. The two residues follow from
$\lim_{s\to1}\theta(s)/(1-s)=(\omega;\omega)_\infty^2$.
Multiplying by $(1-Q)(1-t^{-1})/(1-Q/t)$ gives precisely $a^+a^-$
times the displayed sum.

\paragraph{Equal signs and the cubic relation.}
For $s=w/z$ and distinct indices the ratio of the ordered $++$
coefficients to the reversed ones is
\[
 R(s)/R(s/Q)=G^-(s)g(1/s)/(G^+(s)g(s)).
\]
This follows by expanding the theta products. The ratio for $--$
is its reciprocal. On a single index $s=Q^{-\epsilon}$ for sign
$\epsilon=\pm1$, so the corresponding $G^\epsilon(s)$ vanishes.
These are precisely the quadratic relations.

For a fixed three-step move of sign $\epsilon$, put
$K(x,y)=x^3G^\epsilon(y/x)$.
Multiply each ordered coefficient by $\prod_{i<j}g(z_j/z_i)^\epsilon$.
The quadratic relations make these coefficients proportional, with
one common factor, to
$\operatorname{sgn}(\pi)\prod_{i<j}K(z_{\pi(j)},z_{\pi(i)})$.
First use independent initial coordinates so different strings do not
intersect. Legal orders are connected by swaps from distinct strings.
An illegal order reverses consecutive labels of a single string, giving
a zero factor. Specialize the resulting identities after cancellation.
The cubic relation is therefore the polynomial identity
\[
 \operatorname{Alt}_{x,y,z}
  (x+z)(y^2-xz)K(y,x)K(z,x)K(z,y)=0.
\]
Indeed write $K(x,z)/(xz)=d(x,z)+b(x+z)$, with
$d=x^2/z-z^2/x-a(x-z)$ for constants $a,b$.
Pair each word with its reverse. The term cubic in $d$ vanishes by
$\sum_{\rm cyc}(x+z)(y^2-xz)=0$. The linear term vanishes by
$\sum_{\rm cyc}(y^2-xz)d(x,z)=0$, by expansion.
This checks both Serre relations.

\paragraph{What is identified.}
The two actions use the elliptic toroidal algebra of \cite{RepKO}.
In the pairing of Theorem~\ref{rep:pairing}, multiplication by
\[
 f_z(X)=\frac{\prod_i\Th(zX_i)}
                   {[v^0]\prod_i\Th(vX_i)}
\]
is adjoint to $\Hh(z)$. The normalized eRS shifts in the opposite
direction give the strip operators of Section~\ref{rep:image}. In $\mathrm{eDIM}^{!}$ the
superscript exclamation mark denotes this change of polarization at
finite $N$.
The pairing identifies each polynomial module with a subspace of the
dual of the other. Evaluation on the lattice need not exhaust all
functions there. In particular the pairing does not make $P_\mu(x)$ itself an ordinary eRS eigenfunction of the
spectral labels with eigenvalues $e_r(x)$.
\par\endgroup

%% file: sections/rep-sheaves.tex
\subsection{Two representations on the same multiple curve}\label{rep:sheaves}
\begingroup
\newcommand{\C}{\mathbb C}
\newcommand{\Z}{\mathbb Z}
\newcommand{\K}{\mathbb K}
\newcommand{\D}{\mathsf D}
\newcommand{\Hh}{\mathcal H}
\newcommand{\U}{\mathcal U}
\newcommand{\Gr}{\operatorname{Gr}}
\newcommand{\OO}{\mathcal O}
\newcommand{\TT}{\mathbb T}
\newcommand{\PP}{\mathbb P}
\newcommand{\Y}{\mathcal Y}
\newcommand{\pnt}{\epsilon}
\newcommand{\sa}{\mathfrak s}
\newcommand{\Hom}{\operatorname{Hom}}
The evaluation pairing has a geometric explanation. We first
construct the elementary modifications and their relative Euler
classes. The passage from transposition to a rotation of the two
actions will require a second calculation on the same space in
Section~\ref{rep:hecke}.

\noindent
One space of sheaves carries both finite-particle modules. On the
multiple curve $y^N=0$ we modify a fractional ideal at the origin.
The equation that the modification respect multiplication by $y$
supplies the numerator of the elliptic Ruijsenaars coefficient.
The moving directions of the Grassmannian supply its denominator.
The two modules consist of point classes and tautological functions.
Their evaluation pairing gives transposition. To realize the Miki rotation
we instead exchange a commuting family of Hecke correspondences with
exterior powers of the tautological bundle. A finite Laumon vertex
computes the kernel of this exchange. In
Section~\ref{rep:framing-sheaves} we retain the scalar symmetry of
the trivialization. It records the mode number of a Hecke operator.

\smallskip
We prove these statements for generic $Q,t$ at level $(0,0)$ on the
localized multiplicative cover, formally in the surviving elliptic
parameter $\omega$. Section~\ref{rp:sheaves:global} describes what descends to the
elliptic curve. The geometric Fourier transform here is a change of
representation. Its construction requires more than changing the half
tangent bundle in an elliptic stable envelope.

\subsubsection{Two particles on the double line}
Write $\OO=\C[[z]]$ and $R_2=\OO[y]/(y^2)$. The torus $\TT=(\C^\times)^2$ acts on the
functions $z,y$ with weights $Q^{-1},t$. A lattice $L$ in $R_2[z^{-1}]$
is a rank-two $\OO$-lattice preserved by $y$. The fixed lattices are
\[
 L_{a,b}=\OO z^{-a}y\oplus\OO z^{-b},\qquad a\ge b,\qquad a,b\in\Z .
\]
On $W=L/zL$ the two weights are $V_1=tQ^a,V_2=Q^b$. Multiplication
by $y$ sends the second generator to $z^{a-b}$ times the first.
Thus it acts by zero on $W$ for $a>b$ and by a regular nilpotent
for $a=b$. This is the origin of the partition wall.

\paragraph{The upper modification.}
An extension $L\subset L'\subset z^{-1}L$ of length one chooses a line
$S=zL'/zL\subset W$. The quotient $L'/L$ has character $QS$.
The line must be invariant under $y$. Its equation is the section
\[
 S\xrightarrow{\ y\ } W\longrightarrow W/S
 \quad\text{of}\quad t^{-1}\Hom(S,W/S)=t^{-1}T\PP(W).
\]
The twist makes the section equivariant. We retain its Koszul class
even for the zero section. In particular, treating the fiber as a
plain projective line for $a>b$ would lose the coupling.

\paragraph{Localization.}
Use $\theta(u)=(u;\omega)_\infty(\omega/u;\omega)_\infty$,
$h_\pm(u)=\theta(t^{\pm1}u)/\theta(u)$ and $R_\omega(u)=h_+(u)h_-(Qu)$.
At the first coordinate line put $s=V_1/V_2$. The cotangent weight is
$s$ and the dual equation has weight $ts$. The relative contribution is
$\theta(ts)/\theta(s)$. The second line contributes $h_+(1/s)$,
which vanishes at $a=b$. We use
$\theta_0(u)=1-u$ at $\omega=0$.

At the wall, write a line near the first one as the span of $(1,c)$.
The nilpotent sends this vector to $(c,0)$, so the equation is $c^2=0$.
The surviving contribution is $\theta(t^2)/\theta(t)$, specializing
to $1+t$ for the doubled point at $\omega=0$.

\subsubsection{The two actions at rank two}
On functions of the roots $X_1,X_2$ of $W$, set
$T_i f(X)=f(Q_i X)$, with $Q_i$ multiplying $X_i$ by $Q$.
The upper correspondence pulls the function back from $L'$ and
integrates over the choices at $L$. The lower one chooses a quotient
line of $W$ and requires its kernel to be invariant. For a quotient
of weight $X_i$ the cotangent weight is $X_j/X_i$. Since
$h_+(1/s)=t h_-(s)$, use $t^{-1}$ times the lower integral.
With $s=X_1/X_2$ these are the oval 3 root zero modes
\[
 \rho_3(y^-_0)=h_+(s)T_1+h_+(1/s)T_2,\qquad
 \rho_3(y^+_0)=h_-(s)T_1^{-1}+h_-(1/s)T_2^{-1}.
\]
The full upper modification gives $\D_2(\omega)=tT_1T_2$ in
Ruijsenaars normalization. Each $p_m$ multiplies by $X_1^m+X_2^m$.

\paragraph{Point classes.}
Write $\pnt_{a,b}$ for the point class, paired with $f$ by $f(V_1,V_2)$.
Give it the orbital normalization
\[
 v_{a,b}=t^b\prod_{k=0}^{a-b-1} h_+(tQ^k)\,\pnt_{a,b}.
\]
The same two correspondences, now pushing the class toward the modified
lattice, act in oval 2 by
\begin{align*}
 y^+_0v_{a,b}&=v_{a+1,b}+R_\omega(V_2/V_1)v_{a,b+1},\\
 y^-_0v_{a,b}&=R_\omega(V_2/V_1)v_{a-1,b}+v_{a,b-1}.
\end{align*}
For example, the upper move in the second row contributes
$t^{-1}h_+(1/s)h_+(s/Q)=R_\omega(1/s)$ when $a>b$.
The forbidden terms vanish at $a=b$ since $R_\omega(1/t)=0$.
There is no boundary at $b=0$. The normalized KS pencil has eigenvalue
\[
 \frac{\theta(uV_1)\theta(uV_2)}
 {[u^0]\theta(uV_1)\theta(uV_2)} .
\]
Here $[u^0]$ extracts the constant Laurent coefficient. Its value depends on
the lattice and must be retained.

\paragraph{The first distinction between transposition and rotation.}
Set $C(s)=\sqrt{R_\omega(s)/R_0(s)}$ with constant term one,
canceling the trigonometric factors before specializing. Divide each
upper edge by $C(X_i/X_j)$ and call this operation on point classes $K_1$.
Let $K_2$ be the normalized full upper modification. Then
\[
 K_1 v_{0,0}=C(t)^{-1}v_{1,0},\qquad
 K_1^2 v_{0,0}=\frac{v_{2,0}}{C(t)C(tQ)}
             +R_0(1/(tQ))v_{1,1},\qquad K_2 v_{0,0}=v_{1,1}.
\]
Indeed $C(1/(Qt))=C(t)$. Sending $K_1,K_2$ to multiplication by
$X_1+X_2,X_1X_2$ produces the coefficient
$2-R_0(1/(tQ))=(1+Q)(1-t)/(1-Qt)$ in the monic Macdonald polynomial.
With the vacuum normalization of Theorem~\ref{rp:sheaves:transform}, the result for
every $a\ge b$ is
\[
 \U_2 v_{a,b}
 =\frac{\prod_{k=0}^{a-b-1}C(tQ^k)}{G(X_1,X_2)}
   (X_1X_2)^b P_{(a-b,0)}^0(X_1,X_2;Q,t).
\]
In particular the point of the trivial ideal goes to $1/G$.

\subsubsection{Fractional ideals and the relative Euler class}\label{rp:sheaves:setup}
Let $R_N=\OO[y]/(y^N)$, with the same weights as above. Consider
the space $\Y$ of fractional $R_N$-ideals $L$ with
$z^aR_N\subset L\subset z^{-b}R_N$ for some $a,b\ge0$. These are
rank-one torsion-free sheaves with a trivialization after inverting $z$.
In the basis $e_i=y^{N-i}$, multiplication by $y$ is a regular nilpotent
over the fraction field. Thus $\Y$ is its affine Springer fiber, as in
\cite[Remarks 3.7--3.8]{RepGK}. The elliptic curve of the cohomology
theory is separate from the multiple curve supporting the sheaves.

At finite bounds the conditions of $z$- and $y$-invariance cut out a
projective subscheme of a union of Grassmannians. The universal
$W=L/zL$ is locally free of rank $N$. Indeed it is the cokernel of
multiplication by $z$ from $L/z^aR_N$ into $L/z^{a+1}R_N$,
an injection of vector bundles of constant rank.
Distinct monomials have distinct characters. The fixed points and
their tautological roots are
\begin{equation}\label{rp:sheaves:lattices}
 L_\mu=\bigoplus_{i=1}^N\OO z^{-\mu_i}e_i,\quad
 b\ge\mu_1\ge\cdots\ge\mu_N\ge-a,\qquad V_i=t^{N-i}Q^{\mu_i}.
\end{equation}
In fact $y e_{i+1}=e_i$ gives precisely the displayed inequalities.
The fixed schemes are reduced, being closed in the reduced discrete
fixed Grassmannians.

\paragraph{Coefficient theory.}
We use $\K=\C(Q,t)$ and complete in $\omega$. On each finite stage
at generic equivariant parameters the localized elliptic cohomology
is a sum of the fibers at the torus fixed points. We pull back to the
multiplicative cover and trivialize the Thom factors. In this chart
the elliptic Euler factor for a cotangent weight $u$ is $\theta(u)$.
To specify the operators even over singular loci, we give a coherent
$K$-theory construction with the Tate Euler correction
\[
 B(u)=\frac{\theta(u)}{1-u}=
 \prod_{k\ge1}(1-\omega^ku)(1-\omega^k/u)\in1+\omega\C[u^{\pm1}][[\omega]].
\]
This formula is regular also at $u=1$. Compare the Tate genus in
\cite{RepAFG} and the sheaf conventions in \cite{IntroAO,RepN}. The construction
specifies a model in this chart without identifying unlocalized
equivariant elliptic cohomology with ordinary $K$-theory.

\paragraph{Two directions of a modification.}
For an upper step take $S\subset W$ of rank $r$ and form
$L'=z^{-1}\operatorname{preim}(S)$, taking the preimage in $L$.
For a lower step take a quotient $W\twoheadrightarrow S$ of rank $r$
and let $L'$ be the kernel of $L\to S$. The two formulas in $K$-theory are
\begin{equation}\label{rp:sheaves:shifts}
 W'=W+(Q-1)S\quad\text{and}\quad W'=W+(Q^{-1}-1)S ,
\end{equation}
respectively. For instance in the upper step $W'$ is an extension
of $QS$ by $W/S$. In both cases the chosen subspace (the kernel for
a quotient) must be invariant under $y$.

\subsubsection{Construction before evaluating at the fixed points}
Write $\pi:P\to\Y$ for either Grassmann bundle on a finite stage,
$U$ for the invariant subspace sought, and $T_\pi=\Hom(U,W/U)$.
The Hecke incidence $Z\subset P$ is the zero scheme of
\[
 \sa:U\xrightarrow{y}W\longrightarrow W/U,\qquad
 \sa\in\Gamma(P,t^{-1}T_\pi).
\]
The map $q:Z\to\Y$ remembers $L'$, increasing the upper or lower
bound by one. All maps used for integration are proper at finite bounds.

\paragraph{Homology.}
For an equivariant coherent class $\beta$ at the source, take on $Z$
\begin{equation}\label{rp:sheaves:koszul}
 \sum_j(-1)^j
 [\mathcal H_j(\operatorname{Koszul}(\sa)\otimes\pi^*\beta)]
 \ \prod_{u\in T_\pi^\vee}\frac{B(tu)}{B(u)} .
\end{equation}
The product denotes a multiplicative characteristic class evaluated
by the splitting principle. Multiply by any insertion and push by
$q$. The homology sheaves are supported on $Z$ and annihilated by
its ideal. Flat pullback and the refined zero-section operation commute
with proper pushforward in the transition squares
\cite[Lemma~3.1]{RepAP}. Equivalently one can check compatibility on
the localized point classes. This defines the maps in the direct
limit, completed after taking the union. The Koszul convention uses
the derived incidence even where the classical fiber jumps.

\paragraph{Cohomology.}
For a symmetric Laurent polynomial $f$, pull back $f(W')$ using
\eqref{rp:sheaves:shifts}. Its expression extends to $P$. Integrate over $\pi$
with the Koszul class and the factor in \eqref{rp:sheaves:koszul}. On $P$ their
product is
\[
 \prod_{u\in T_\pi^\vee}(1-tu)\frac{B(tu)}{B(u)}
 =\prod_{u\in T_\pi^\vee}\theta(tu)\frac{1-u}{\theta(u)} .
\]
This is a Grassmann pushforward of a class defined before
localization. It is adjoint to the homology operation by the projection
formula. Equivariant localization divides by $\prod(1-u)$, leaving
\begin{equation}\label{rp:sheaves:relative}
 \prod_{u\in T_\pi^\vee}\frac{\theta(tu)}{\theta(u)} .
\end{equation}
For a point class $\pnt_\mu$ in homology the same calculation takes
place entirely on $\Gr(U,W_\mu)$. Its pullback is the structure sheaf
of this fiber. Pushing the Koszul class into the smooth Grassmannian
computes its coefficients in the fixed point pushforward basis.
By concentration, the inclusion $Z\hookrightarrow P$ sends each
localized point generator to that same generator. Finally $q$ sends
it to $\pnt_{\mu'}$. No tangent Euler factor of a singular Springer
fiber has been divided out.

\paragraph{Normalization.}
For upper rank $r$ use the scalar $t^{\binom r2}$. For lower rank one
use $t^{1-N}$. To obtain mode $m$ in rank one insert $S^m$ in the
upper direction and $(S/Q)^m$ in the lower direction. These choices
use the same line at the two ends of a single edge.

\subsubsection{Two subspaces of the same localized cohomology}
Take the inverse limit of fixed point restrictions over the bounds
in \eqref{rp:sheaves:lattices}. A function in this limit assigns a scalar in
$\K[[\omega]]$ to each signature. Let $\delta_\mu$ be the function
supported at $\mu$ with value one. We distinguish this function from
the point pushforward $\pnt_\mu$ and from the formal delta
$\delta(u)=\sum_{m\in\Z}u^m$. Write $\delta$ in currents only as a
generating series of insertions. On arbitrary fixed restrictions the
pullback and integration are the finite sum over invariant coordinate
subspaces, with weights \eqref{rp:sheaves:relative}. Let $p_m$ denote the power sum
of $W$, $m\ne0$. Use the level-zero normalization of Section~\ref{rep:3},
\[
 \alpha_m=\frac{(1-t^{-m})(1-(t/Q)^m)}m\,p_m,\qquad
 y^\pm(w)=x^\pm(w)/a^\pm_\omega,
\]
\[
 a^\pm_\omega=(1-t^{\pm1})
 \frac{(\omega(t/Q)^{\pm1};\omega)_\infty(\omega t^{\mp1};\omega)_\infty}
 {(\omega;\omega)_\infty(\omega Q^{\mp1};\omega)_\infty}.
\]

\begin{theorem}\label{rp:sheaves:modules}
The elementary correspondences act on two invariant subspaces
as the level-$(0,0)$ elliptic toroidal modules of ovals 3 and 2.

\smallskip
\noindent\textup{(i)} On the tautological classes
$f(W)$, for $f\in\K[X_1^{\pm1},\dots,X_N^{\pm1}]^{S_N}[[\omega]]$,
$p_m$ multiplies by $\sum_i X_i^m$ and
\begin{align}
 y^-(w)&=\sum_i\delta(X_i/w)\prod_{j\ne i}h_+(X_i/X_j)\,T_i,\notag\\
 y^+(w)&=\sum_i\delta(X_i/(Qw))\prod_{j\ne i}h_-(X_i/X_j)\,T_i^{-1}.
 \label{rp:sheaves:coho}
\end{align}
The upper rank-$r$ operation is the ordinary eRS Hamiltonian
\begin{equation}\label{rp:sheaves:Dr}
 \D_r(\omega)=t^{\binom r2}\sum_{|I|=r}
 \prod_{i\in I,\,j\notin I}h_+(X_i/X_j)\,T_I,\qquad T_I=\prod_{i\in I}T_i .
\end{equation}

\noindent\textup{(ii)} On the functions of finite support at each order
in $\omega$ put $n(\mu)=\sum_i(i-1)\mu_i$ and
\[
 v_\mu=d_\mu\delta_\mu,\qquad
 d_\mu=t^{-n(\mu)}\prod_{i<j}\prod_{k=1}^{\mu_i-\mu_j}
 h_-(t^{j-i}Q^k).
\]
Then $p_m v_\mu=(\sum_i V_i^m)v_\mu$ and
\begin{align}
 y^+(w)v_\mu&=\sum_i\delta(V_i/w)
 \prod_{j<i}R_\omega(V_i/V_j)\,v_{\mu+e_i},\notag\\
 y^-(w)v_\mu&=\sum_i\delta(V_i/(Qw))
 \prod_{j>i}R_\omega(V_j/V_i)\,v_{\mu-e_i}.
 \label{rp:sheaves:waves}
\end{align}
Here $e_i$ in a signature is a unit vector. Only dominant moves occur.
The same module is realized in homology with
\begin{equation}\label{rp:sheaves:g}
 v_\mu=\pnt_\mu/g_\mu^\omega,\qquad
 g_\mu^\omega=t^{-n(\mu)}
 \prod_{i<j}\prod_{k=0}^{\mu_i-\mu_j-1} h_+(t^{j-i}Q^k)^{-1}.
\end{equation}
\end{theorem}

\begin{proof}
For the upper subset $I$ the weights in $T_\pi^\vee$ are $X_i/X_j$
for $i\in I$, $j\notin I$. Formula \eqref{rp:sheaves:relative} and the shift
\eqref{rp:sheaves:shifts} prove \eqref{rp:sheaves:Dr}. At a tied adjacent pair an upper
step selecting the later row alone has a factor $h_+(t^{-1})=0$.
The lower calculation uses the inverted weights and
$t^{-1}h_+(1/s)=h_-(s)$. This proves \eqref{rp:sheaves:coho} including its
vanishing at the walls. The push preserves Laurent polynomials at
each order by Grassmann integration. Alternatively the possible
simple diagonal poles cancel between terms related by a transposition.
The map $f\mapsto f(W)$ is injective by Zariski density of
\eqref{rp:sheaves:lattices} as the bounds grow. Indeed the successive gaps and
$\mu_N$ vary independently, and $Q$ has infinite order.

Put $P_i^\pm(X)=\prod_{j\ne i}h_\pm(X_i/X_j)$ and denote the
two products in \eqref{rp:sheaves:waves} by $A_i^\pm(V)$. For a legal edge,
write $V'=Q_i V$. The identity
\[
 \frac{d_{\mu+e_i}}{d_\mu}
 =\prod_{j<i}\frac1{h_+(V_i/V_j)}
  \prod_{j>i}h_-(QV_i/V_j)
 =\frac{P_i^-(V')}{A_i^+(V)}
\]
gives the upward amplitude by applying the backward operator to a
function supported at $\mu$. The return amplitude follows from
\[
 P_i^+(V)P_i^-(V')=A_i^+(V)A_i^-(V')
   =\prod_{j\ne i}R_\omega(V_i/V_j),
\]
where $R_\omega(s)=R_\omega(1/(Qs))$. On point pushforwards the
upper amplitude is $P_i^+(V)g_{\mu+e_i}^\omega/g_\mu^\omega=A_i^+(V)$
by \eqref{rp:sheaves:g}. This also gives the reverse by the same two-step identity.

The point action is precisely \cite[Prop.~C.1]{RepKO} at $u=t^{N-1}$.
The current relations, including the cubic relation, hold there.
They transfer to the tautological action by the nondegenerate pairing
$\langle v_\mu,f\rangle=f(V_\mu)/g_\mu^\omega$ and the anti-involution
fixing $p_m$ and exchanging $y^\pm$ in Theorem~\ref{rep:pairing}. This argument
fixes the direction of the left action independently of any convention
for difference operators. Equivalently, a finite word at one lattice
point uses finitely many neighbors. Each fixed coefficient of a
defining relation is therefore tested on functions of finite support.
\end{proof}

\paragraph{The same path in the three realizations.}
We summarize the conventions in
Theorem~\ref{rp:sheaves:modules}. The identification of the two
finite-support realizations sends $d_\mu\delta_\mu$ to
$\pnt_\mu/g_\mu^\omega$, where $g_\mu^\omega$ is the $g_\mu$
of Theorem~\ref{rep:pairing}.

\par\smallskip
\begingroup
\small
\setlength{\tabcolsep}{4pt}
\renewcommand{\arraystretch}{1.12}
\noindent\begin{tabularx}{\linewidth}{@{}>{\raggedright\arraybackslash}p{.28\linewidth}
  >{\raggedright\arraybackslash}X >{\raggedright\arraybackslash}X@{}}
\toprule
Realization & Vector or function & Upper modification in row $i$ \\
\midrule
Finite-support module of oval~2
 & $v_\mu=d_\mu\delta_\mu$
 & $A_i^+(V)v_{\mu+e_i}$ \\
Transposed action of oval~3
 & $f(W)$ evaluated at $V$
 & $P_i^+(V)f(Q_iV)$ \\
Localized coherent homology
 & $\pnt_\mu=g_\mu^\omega v_\mu$
 & $P_i^+(V)\pnt_{\mu+e_i}$ \\
\bottomrule
\end{tabularx}
\endgroup
\par\smallskip
Here the entries describe individual summands of the zero modes.
Work over $\K[[\omega]]$, $\K=\C(Q,t)$. Localization inverts
the Euler factors $1-u$ for nontrivial moving characters $u$,
equivalently $\theta(u)$ since $B(u)$ is a unit. For the
diagonal identification we also need the factors
$h_+(t^{j-i}Q^d)$ for $0\le d<\mu_i-\mu_j$ and
$h_-(t^{j-i}Q^d)$ for $1\le d\le\mu_i-\mu_j$, $i<j$, to be
units. Their numerators and denominators have nonzero constant
terms for independent $Q,t$. The zeros on forbidden edges
are never inverted.

Let $U_i$ denote the upper point operation in row $i$ and
$D_i=P_i^+(X)T_i$ the corresponding summand on functions.
Take a legal path in rows $i$ then $j$, and put
$\nu=\mu+e_i+e_j$, $V'=Q_i V$ and $V''=Q_j V'$. In the
three conventions this gives
\[
 \begin{aligned}
 U_jU_i v_\mu
     &= A_i^+(V)A_j^+(V')v_\nu,\\
 (D_iD_j f)(V)
     &= P_i^+(V)P_j^+(V') f(V''),\\
 U_jU_i\pnt_\mu
     &= P_i^+(V)P_j^+(V')\pnt_\nu .
 \end{aligned}
\]
Indeed the first coefficient is the last times
$g_\nu^\omega/g_\mu^\omega$. In the restriction basis the same
path takes $\delta_\mu$ to
$P_i^-(V')P_j^-(V'')\delta_\nu$.
Transposition reverses the product, so the first shift in
$D_iD_j$ acts also on the coefficient of $D_j$.

\paragraph{The two commuting families.}
Under $v_\mu\mapsto P_\mu^\omega$ the normalized KS current of
Theorem~\ref{thm:dual-all-rank-pieri} is the normalized elliptic Euler product
\[
 \Hh(u)=\frac{\prod_i\theta(uV_i)}
 {[u^0]\prod_i\theta(uV_i)}.
\]
In the tautological subspace it is multiplication by the same function
of $X$. The unmodified upper rank-$r$ correspondence on point classes
is adjoint to \eqref{rp:sheaves:Dr}. On $v_\mu$ its strip coefficient is
\[
 A_I^\omega(V)=\prod_{\substack{j<i\\ i\in I,\ j\notin I}}
 R_\omega(V_i/V_j).
\]
For the proof, apply \eqref{rp:sheaves:g} to every crossing pair. Each pair
inside $I$ contributes $t^{-1}$ from $t^{-n(\mu)}$, canceling
$t^{\binom r2}$. This also covers the determinant shift.

\subsubsection{Finite stages and the localization argument}
The Koszul construction also gives information before localization.
Consider the projective stages parametrizing $L\subset z^{-b}R_N$
of colength $d$ with $z^{d-b}R_N\subset L$, for $b,d\ge0$.
They suffice componentwise. Indeed a length-$d$ module over the local
ring is killed by $z^d$ on geometric fibers. We can take reductions
for the following argument since coherent $G_0$ is invariant under
nilpotent thickenings by d\'evissage. The upper rank-$r$ step lands
at $(b+1,d+N-r)$ and the lower at $(b,d+r)$.

\begin{proposition}
Each of these stages has free equivariant coherent $G_0$ over
$R(\TT)$ with rank equal to its number of monomial ideals.
\end{proposition}
\begin{proof}
Translate by $z^b$, and denote the resulting ideal in $\OO^N$ by $I$.
Filter by $\OO^i$ in the ordered basis of Section~\ref{rp:sheaves:setup}.
The image of $I_i=I\cap\OO^i$ in its last coordinate is $z^{a_i}\OO$.
The integers satisfy
$0\le a_1\le\cdots\le a_N$ by $y$-invariance and $\sum_i a_i=d$.
Fixing them gives a locally closed stratum by the intersection
dimensions. Semicontinuity orders the strata in a closed filtration.

Given $I_{i-1}$, the next generator is $z^{a_i}e_i+c$ with $c$
unique modulo $I_{i-1}$. For $i\ge2$ the map
\[
 y:\OO^{i-1}/I_{i-1}\longrightarrow\OO^{i-2}/I_{i-2}
\]
is surjective with kernel of dimension $a_{i-1}$. The class of
$z^{a_i}e_{i-1}$ in $\OO^{i-1}/I_{i-1}$ lies in the displayed target
since $a_i\ge a_{i-1}$. The equation on $c$ is that its image cancel
this class. Thus the stratum is an iterated affine bundle over a point.
For clarity these affine bundles admit equivariant sections. At
each step the base is affine by induction, so the affine linear
equation has a section. Projecting to the appropriate torus weight
gives an equivariant solution. The homogeneous solutions form a
vector bundle by the constant ranks. This describes the reduced
stratum in families by the universal quotient bundles.

By homotopy invariance each stratum contributes at most one generator
to $G_0^{\TT}$ by the localization exact sequence. Each has one
monomial ideal, and concentration gives rank equal to the total
number of these ideals. A surjection from a free module of this
rank has torsion kernel, hence zero kernel.
\end{proof}

Thus identities among the geometric operations on homology that are
defined over the character ring can be tested by concentration,
coefficient by coefficient after clearing any common scalar
denominators. This concerns the operators in \eqref{rp:sheaves:koszul}.
Diagonalization, the orbital basis and the Fourier kernel still use
generic parameters.

\subsubsection{Relation to earlier work}
The regular nilpotent geometry enters through \cite{RepGK}. The
elliptic toroidal module to be recovered is the finite tensor
construction of \cite{RepKO}. The Hecke action of \cite{RepN} concerns
stable sheaves on a smooth surface. Here the rank is the thickness
of a multiple curve, and the equation of invariance under $y$
enters the relative Euler class. The role of the finite Laumon
spaces is different again. They compute the wave and the transform
of its state by two characteristic classes on the same flags.
\par\endgroup

%% file: sections/rep-meromorphic.tex
\subsection{A meromorphic presentation by generators and relations}\label{rep:meromorphic}
\begingroup
\newcommand{\C}{\mathbb C}
\newcommand{\Z}{\mathbb Z}
\newcommand{\cP}{\mathcal P}
\newcommand{\cB}{\mathscr B}
\newcommand{\LL}{\mathscr L}
\newcommand{\CC}{\mathsf C}
\newcommand{\BB}{\mathsf B}
\newcommand{\bc}{\widehat{\mathsf C}}
\newcommand{\bb}{\widehat{\mathsf B}}
\newcommand{\vct}{(1,\ldots,1)}
\newcommand{\Alg}{\mathcal A}
\newcommand{\Dyn}{\mathcal D}
\newcommand{\Mom}{\mathcal M}
\newcommand{\Cart}{\mathcal H}
\newcommand{\Sym}{\operatorname{Sym}}
\newcommand{\Res}{\operatorname{Res}}
\newcommand{\Mer}{\operatorname{Mer}}
\newcommand{\Sf}{\mathscr S}
\newcommand{\ket}[1]{\lvert #1\rangle}
\newcommand{\sg}{\mathfrak q}
In Section~\ref{rep:2} we used formal Laurent modes. The ordered
modifications of Section~\ref{rep:sheaves} and the determinant
translates of Section~\ref{rep:strips} also make sense with
meromorphic coefficients. Retaining the dynamical coordinate
makes it possible to formulate relations before specifying $N$.
We separate this construction from the question of a rotation,
which we address in Section~\ref{rep:rigidity}.

What algebra do the one-box correspondences on the two Ruijsenaars
modules see? We construct an algebra of meromorphic elliptic currents
with two moment maps. Its defining relations are independent of the
number of particles. Ordered tensor products of the one-row action
detect every element. The same-sign relations have lengths two and
three. We give a cubic in the spectral parameters of the original
determinants.

\subsubsection{Two particles and the three elliptic factors}\label{rep:threefactors}
Write $E=\C^\times/\omega^\Z$, $0<|\omega|<1$. Suppose
$Q^i t^j\in\omega^\Z$ only for $i=j=0$. Set
\[
 s=t/Q,\quad \sg=\{Q,t^{-1},s\},\quad
 \theta(u)=(u;\omega)_\infty(\omega/u;\omega)_\infty .
\]
Use the rigidified Poincar\'e line $\cP(u,s)$ with multipliers
$s^{-1}$ and $u^{-1}$ in its two variables. Put
$\LL(u)=\cP(u,s)$ and $\cB=\cP(Q,s)$. The normalized factors are
\begin{align}
 b(y)&=\frac{\theta(ty)}{\theta(Qy)},&
 p_z(u)&=\frac{b(zu)}{b(z)},&
 \ell&=\frac{\theta(t)\theta(Q/t)}{\theta(Q)},\notag\\
 R(u)&=\frac{\theta(tu)\theta(Qu/t)}{\theta(u)\theta(Qu)},&
 r(u)&=R(u)/\ell,&
 g(u)&=\frac{r(u/Q)}{r(u)}. \label{rp:toroidal:factors}
\end{align}
Here $r$ is elliptic in the argument and both parameters. In fact
$R$ and $\ell$ have the same parameter multipliers. Also $p_z$
is a section of $\LL$. Theta inversion gives
\begin{equation}\label{rp:toroidal:g}
 r(1/(Qu))=r(u),\qquad
 g(u)=\frac{r(1/u)}{r(u)}
     =\prod_{\alpha\in\sg}\frac{\theta(\alpha u)}{\theta(u/\alpha)}.
\end{equation}

Take integral labels $\mu=(a,b_0)$ and put $X=tQ^a$, $Y=Q^{b_0}$.
The auxiliary variable $\xi$ carries $\cP(\xi,s)$ and
$T\varphi(\xi)=\varphi(Q\xi)$. Let $f$ and $h$ be meromorphic
sections of $\LL$ and $\LL^{-1}$, respectively. The two one-box
currents and the Cartan current act by
\begin{align}
 E(f)\ket{\mu}
 &=\ell^{-1}f(X)T^{-a}\ket{a+1,b_0}
   +r(Y/X)f(Y)T^{-b_0}\ket{a,b_0+1},\notag\\
 F(h)\ket{\mu}
 &=\ell r(Y/X)h(X/Q)T^{a-1}\ket{a-1,b_0}
   +h(Y/Q)T^{b_0-1}\ket{a,b_0-1},\label{rp:toroidal:two}\\
 K(v)\ket{\mu}&=r(v/X)r(v/Y)\ket{\mu}.\notag
\end{align}
Here $E(f)$ denotes a generator, distinguished by its argument from
the curve $E$. We write the translations to the left of kets to
indicate their action on incoming sections. For $a=b_0$ the two
forbidden moves have the factor $r(1/t)=0$. Taking $f=p_z$,
$h=p_w^{-1}$ recovers the operators $U(z),L(w)$ of Section~\ref{rp:dynamical:mixed}.

\paragraph{Two paths.}
Raise the first row, then the second. The pair contributes
$r(Y/(QX))$. Reversing the order gives $r(Y/X)$. The quotient
is $g(Y/X)$ and the common translation is $T^{-a-b_0}$.
The change of the Cartan eigenvalue after the first move is
$g(v/X)$. For a lower move at the edge $X/Q$ it is
$g(v/(X/Q))^{-1}$. Thus the same elliptic function governs both
the interchange of edges and the Cartan action. The edge label
is the value at the \emph{lower} endpoint of the edge.

For the mixed commutator put $A(u)=f(u)h(u)$. The two orders of
a move on distinct rows cancel. On the original ket one is left with
\[
 A(X)r(X/Y)+A(Y)r(Y/X)-A(X/Q)r(Y/X)-A(Y/Q)r(X/Y).
\]
These are $\theta'(1)$ times the four row residues of
$A(u)K(u)\,du/u$. Moving to the poles of $A$ gives the mixed
relation below. In particular
\begin{equation}\label{rp:toroidal:spectral}
 [F(p_w^{-1}),E(p_z)]
 =\frac{\theta(s)b(w)}{b(z)b(w/(Qz))}
     \bigl(K(1/(tw))-K(1/(Qz))\bigr).
\end{equation}
For example the residue of $p_z(u)/p_w(u)$ with $du/u$ at
$1/(Qz)$ is $\theta(s)b(w)/(\theta'(1)b(z)b(w/(Qz)))$.
The residue at $1/(tw)$ has the opposite sign.
These are relations of the \emph{summed} currents. The quotient
of the two path weights by itself would give no such statement.

\subsubsection{Two moments from the determinant translates}\label{rp:toroidal:moments}
Write $d=|\mu|$ for the sum of the parts, including negative parts,
and $k(\mu)=\sum_i\binom{\mu_i}{2}$. For two particles put
\[
 y=\xi Q^{-\binom a2-\binom{b_0}2},\qquad
 y_+=yQ^{a+b_0},\qquad y_-=yQ^{-a-b_0}.
\]
An upper edge on the first row evaluates the incoming section at
$Q^{-a}\xi$. As $k(a+1,b_0)=k(a,b_0)+a$, the incoming $y$
at this argument equals the outgoing $y$ at $\xi$. The two
incoming moments are therefore $Q^{-1}y_+$ and $Q y_-$ in terms
of the outgoing ones. The same computation works on the second
row, including at the wall.

\paragraph{Why these arguments.}
The unmodified Laumon matrix transports $y=\xi Q^{-k(\mu)}$
unchanged. On the two adjacent determinant translates of an
$N$-part signature one has
\[
 k(\mu+\vct)=k(\mu)+d,\qquad
 k(\mu-\vct)=k(\mu)-d+N .
\]
Thus $y_-=\xi Q^{-k(\mu+\vct)}$ and
$y_+=Q^N\xi Q^{-k(\mu-\vct)}$. The scalar $Q^N$ makes
the two arguments coincide at $d=0$. This choice makes the two
moments exchange under reflection. They are evaluated on a single
auxiliary curve in each weight space.

Let $M=\Mer(E)$ and $\Mom=M\otimes_\C M$, embedded in
$\Mer(E^2)$. Denote the two copies by $m_+(a),m_-(a)$.
In a representation they multiply by $a(y_+),a(y_-)$.
Let $\sigma$ be the automorphism of $\Mom$ given by
\[
 (\sigma A)(y_+,y_-)=A(Q^{-1}y_+,Qy_-).
\]
For any current word $W$ of charge $n$, with each upper edge
counted as $1$ and each lower edge as $-1$, we obtain
\begin{equation}\label{rp:toroidal:moment}
 W A=\sigma^n(A) W,\qquad A\in\Mom.
\end{equation}
Cartan evaluations have charge zero. While a fixed degree gives
only $y_+/y_-=Q^{2d}$, the union of these curves is Zariski dense
in $E^2$. Separate meromorphic functions have defined restrictions
as meromorphic functions on every one of them. This explains the
use of the tensor product in place of its fraction field.

\subsubsection{A presentation independent of particle number}\label{rp:toroidal:pres}
Work first at fixed generic parameters over $\C$. Define $\Alg$
by the following generators and relations, with finite sums of finite
words. Take $E(f),F(h)$ linear in
$f\in\Mer(E,\LL)$, $h\in\Mer(E,\LL^{-1})$. Allow poles of
arbitrary finite order. The Cartan generators are the coefficients
\[
 K(ve^\epsilon)=\sum_{j\ge0}K_v^{[j]}\epsilon^j,
 \qquad v\in E,\qquad K(v)=K_v^{[0]} .
\]
This means the Taylor expansion in a logarithmic coordinate, with
independent symbols at different $v$. Only finitely many coefficients
enter any relation. We impose the following rules.

\paragraph{Cartan and mixed relations.}
All Cartan coefficients commute. For all $v$ impose
\begin{align}
 K(v)E(f)&=E\bigl(g(v/\cdot)f\bigr)K(v),\notag\\
 K(v)F(h)&=F\bigl(g(v/\cdot)^{-1}h\bigr)K(v),\label{rp:toroidal:cartan}\\
 [F(h),E(f)]&=-\theta'(1)
 \sum_{v\in\operatorname{poles}(fh)}
 \Res_{u=v} f(u)h(u)K(u)\frac{du}{u}.\label{rp:toroidal:res}
\end{align}
Use every Taylor coefficient of \eqref{rp:toroidal:cartan}. To
define~\eqref{rp:toroidal:res} at a multiple test pole $v$, put
$u=ve^\epsilon$ and write $f(u)h(u)=\sum_{r\ge-m}a_r\epsilon^r$.
Since $du/u=d\epsilon$, the residue is the finite sum
\[
 \Res_{u=v} f(u)h(u)K(u)\frac{du}{u}
      =\sum_{j=0}^{m-1}a_{-1-j}K_v^{[j]} .
\]
In particular a double pole contributes
$a_{-2}K_v^{[1]}+a_{-1}K_v^{[0]}$. For the two translates in
\eqref{rp:toroidal:spectral}, let $w=Qz/t$ and $v=1/(Qz)$,
with both normalizations regular and nonzero. The only test
pole is then $v$, so $a_{-1}=0$ by the residue theorem. Expanding
the two theta quotients gives the coincident relation
\[
 [F(p_w^{-1}),E(p_z)]
 =-\frac{\theta(s)\theta(s^{-1})b(w)}{\theta'(1)b(z)}K_v^{[1]} .
\]
This definition uses only the generators at $v$. In a realization
where the Cartan current is holomorphic near $v$, Taylor expansion
also recovers this formula from the two distinct poles. No topology
relating the abstract symbols at different points is assumed.

\paragraph{Same-sign relations.}
Use the elliptic shuffle factor
\[
 \zeta(x)=\frac{\prod_{\alpha\in\sg}\theta(\alpha x)}{\theta(x)^3},
 \qquad \frac{\zeta(x)}{\zeta(1/x)}=g(x).
\]
For an ordered $m$-fold test tensor $A$ put
\begin{equation}\label{rp:toroidal:shuffle}
 \Sf_m^\pm A=\Sym\left[
 A(u_1,\ldots,u_m)
 \prod_{i<j}\zeta\bigl((u_i/u_j)^{\pm1}\bigr)\right].
\end{equation}
Symmetrization sums over all permutations. A pure tensor corresponds
to a word with arguments from left to right. Impose
\[
 E^{(m)}(A)=0\quad(A\in\ker\Sf_m^+),\qquad
 F^{(m)}(A)=0\quad(A\in\ker\Sf_m^-),\qquad m=2,3.
\]
The tests are finite sums of products of one-variable sections.
Allowing arbitrary moving poles in them would change the problem.

For example, an upper quadratic relation is specified by
$A(u,v)\zeta(u/v)+A(v,u)\zeta(v/u)=0$.
The cubic is a genuine additional relation, as shown in
Section~\ref{rp:toroidal:cubic}. Define $\Dyn$ by adjoining $\Mom$ and
\eqref{rp:toroidal:moment} to $\Alg$. We use superscript $\times$ on an
algebra here to denote the version with all $K(v)^{-1}$ adjoined.
The group of units will be written $\mathrm{Units}(-)$.

\begin{theorem}\label{rp:toroidal:main}
Let $\Cart=\C[K_v^{[j]}:v\in E,\ j\ge0]$ and
$S^\pm=\bigoplus_{m\ge0}\operatorname{im}\Sf_m^\pm$ with the
shuffle products induced by concatenation. Multiplication in
normal order gives vector space isomorphisms
\begin{align*}
 S^+\otimes\Cart\otimes S^-&\simeq\Alg,\\
 \Mom\otimes S^+\otimes\Cart\otimes S^-&\simeq\Dyn .
\end{align*}
For their localized versions replace $\Cart$ by
$\Cart[K(v)^{-1}:v\in E]$. The ordered modules with arbitrary
generic row parameters in all ranks are jointly faithful.
\end{theorem}
We prove the theorem in Sections~\ref{rp:toroidal:particles}, \ref{rp:toroidal:local}
and~\ref{rp:toroidal:pbw}. In particular these relations give the whole
kernel for that family. Theorem~\ref{rep:fixed-kernel} determines the additional
relations at each fixed particle number.

\subsubsection{Ordered particle modules in arbitrary rank}\label{rp:toroidal:particles}
Choose anchors $a_i\in E$ and nonzero frames
$\lambda_i\in\LL(a_i)$. For $\mu\in\Z^N$ put $V_i=a_i Q^{\mu_i}$
and let $e_i$ be the $i$th coordinate vector. The formulas are
\begin{align}
 E(f)\ket\mu&=\sum_i
 \frac{f(V_i)}{\lambda_i}\prod_{j<i}r(V_i/V_j)
 T^{-\mu_i}\ket{\mu+e_i},\notag\\
 F(h)\ket\mu&=\sum_i
 \lambda_i h(V_i/Q)\prod_{j>i}r(V_j/V_i)
 T^{\mu_i-1}\ket{\mu-e_i},\label{rp:toroidal:action}\\
 K(v)\ket\mu&=\prod_i r(v/V_i)\ket\mu.\notag
\end{align}
On either edge $\mu\to\nu$ the numerical section belongs to
$\cB^{k(\nu)-k(\mu)}$ by the biextension law. The shift
$T^{k(\mu)-k(\nu)}$ cancels this line. In particular the
spectral currents act with both parameter periods respected.
Use generic anchors as variables, so identities are identities of
meromorphic matrices. A numerical specialization must avoid the
poles of the finite collection of operations being evaluated.

\paragraph{Assembly.}
Label an upper edge by $u=V_i$ and a lower edge by $u=V_i/Q$.
For consecutive lists of rows $A,B$, an upper edge in $B$ acquires
$K_A(u)$ and a lower edge in $A$ acquires $K_B(u)$. The latter
follows from $r((V_i/Q)/V_j)=r(V_j/V_i)$. Thus the rule on edge
weights is
\[
 E_{AB}=E_A+K_A E_B,\qquad
 F_{AB}=F_A K_B+F_B,\qquad K_{AB}=K_A K_B.
\]
Each Cartan factor is evaluated at the edge in the other list.
Associativity follows by multiplying the factors from the other
lists. We use a common auxiliary line and the moments of the total
signature. These formulas describe concatenation of representations.
They do not by themselves define a coproduct in an algebraic tensor
product of the smeared currents. In fact the ordered assembly cannot
be induced by a map with values in the ordinary algebraic tensor
product of two copies of $\Alg$. Start two rows with independent
anchors $u,v$ and signatures $(0,0)$. The coefficient for raising
the second row is $f(v)r(v/u)$ up to a choice of frame. For nonzero
$f$ it has moving poles at $v=u,u/Q$. Any finite sum of tensor
products of one-row words has only fixed one-variable poles in
these anchors. A coproduct realizing this assembly must therefore
allow poles on the translated diagonals. The same test applies
with moment coefficients at a fixed auxiliary argument.

\paragraph{Verification.}
Equation \eqref{rp:toroidal:cartan} follows by changing one $V_i$. Distinct
upper and lower moves commute path by path. When the upper index
is later than the lower one the shared pair gives
$r(x)r(Qx)$ in both orders at the initial later-to-earlier ratio
$x$. Otherwise there is no shared factor. For a return, the
coefficient of $[F(h),E(f)]$ is
\[
 \sum_i\left[
 (fh)(V_i)\prod_{j\ne i}r(V_i/V_j)
 -(fh)(V_i/Q)\prod_{j\ne i}r(V_j/V_i)\right].
\]
The residues of $r(x)\,dx/x$ at $1,1/Q$ are
$\pm1/\theta'(1)$. The residue theorem gives \eqref{rp:toroidal:res}.

For a fixed upper endpoint the edge arguments on each row form
a string $V_i,QV_i,\ldots$ read from right to left in the word.
In the shuffle sum any illegal ordering reverses two consecutive
members of a string and contains $\zeta(1/Q)=0$. On a legal
ordering every within-row factor $\zeta(Q^j)$, $j>0$, is
nonzero. Two legal orders are connected by adjacent interchanges
of different rows. Both the path weight and the shuffle weight
change by $g(u/v)$ for the order $(u,v)$ relative to $(v,u)$.
This is the two-row calculation of Section~\ref{rep:threefactors}. Therefore the matrix
coefficient is the shuffle sum times a common nonzero factor at
generic anchors. Lower strings reverse the order and use
$\zeta(v/u)$. This proves all the same-sign relations, including
the repeated-row terms. Specialize the original undivided
coefficients at a wall. Dividing two vanishing shuffle weights
there would be incorrect.

\paragraph{The two ovals.}
Return to $a_i=t^{N-i}$, $\lambda_i=\ell^{N-i}$.
This choice makes the upper coefficient
$\ell^{1-N}f(V_i)\prod_{j<i}R(V_i/V_j)$ and the lower coefficient
$h(V_i/Q)\prod_{j>i}R(V_j/V_i)$. Dominant integral signatures
form an invariant subspace. For an action defined on all such
signatures one can take test poles and Cartan evaluation points
outside $\langle Q,t\rangle\subset E$. This condition is stable
under \eqref{rp:toroidal:cartan} and \eqref{rp:toroidal:res}. At the special anchors one
should impose relations on the resulting operators meromorphically
before making numerical substitutions.

Let $\CC$ be the monic finite Laumon matrix from signatures to
symmetric monomials, and put
$\bc_{\nu\mu}=\CC_{\nu\mu}T^{k(\mu)-k(\nu)}$. Its entries preserve
$d$, hence it intertwines both moments. Write $A^{\widehat j}(z)$
for the alternating determinant of columns
$x_i^l\theta(zt^l T_i)$ with $l=N,\ldots,0$ omitting $j$,
where $T_i$ multiplies $x_i$ by $Q$ in the argument. Set
\[
 \BB_r(z)=
 \frac{(A^{\widehat N}(z))^{-1}A^{\widehat{N-r}}(z)}
      {b(z)^r\ell^{r(N-1)-\binom r2}} .
\]
The hat on a matrix adds the same translation as on $\CC$.
The omitted-column Pieri formula of Theorem~\ref{thm:dual-all-rank-pieri} and
the line calculation of Section~\ref{rep:strips} give
\begin{align*}
 \bc E(p_z)\bc^{-1}&=\bb_1(z),&
 \bc F(p_w^{-1})\bc^{-1}&=\bb_N(w)^{-1}\bb_{N-1}(w).
\end{align*}
The Cartan function on the point side is
\[
 K_\mu(v)=
 \frac{d_\mu(1/(tv))\,d_\mu(t/(Qv))}
      {\ell^N d_\mu(1/v)\,d_\mu(1/(Qv))},
 \qquad d_\mu(z)=\prod_i\theta(zV_i).
\]
Consequently the spectral divisor of the KS pencil supplies the
Cartan action. This identifies the current in the two realizations
at the level of meromorphic ratios. Extracting the zero Laurent
mode of the pencil requires a lift. Every meromorphic test section
is spanned by simple-pole probes and their parameter derivatives
in local frames. Indeed, their principal parts span at each pole
and $H^0(E,\LL^{\pm1})=H^1(E,\LL^{\pm1})=0$. This also explains
how to transport higher test poles to the determinant side.

\subsubsection{An explicit elliptic Serre relation}\label{rp:toroidal:cubic}
Here is a cubic that can be tested using only the original spectral
determinants. Choose six distinct generic points $P$ with lifts
satisfying $\prod_{p\in P}p=s$. Put
\begin{align*}
 z_p&=1/(Qp),\qquad
 d_p=\frac{\theta(s/p)}
 {\theta(s)\theta(1/p)\prod_{b\in P\setminus\{p\}}\theta(p/b)},\\
 B(u,v,w)&=(uv)^3\theta(uw/v^2)\theta(uvw)^2
                 \prod_{\alpha\in\sg}\theta(\alpha w/u).
\end{align*}
\begin{proposition}\label{rp:toroidal:serre}
With $U(z)=E(p_z)$ one has the identity
\[
 \sum_{p,q,r_0\in P}
 B(p,q,r_0)d_p d_q d_{r_0}\,U(z_p)U(z_q)U(z_{r_0})=0 .
\]
It holds in every particle number and is independent of the
quadratic relations within the positive half.
\end{proposition}
\begin{proof}
For $a=u/v$, $b=v/w$, $c=w/u$, set
$H=(\wp(a)-\wp(b))\zeta(c)$, using the Weierstrass function
in a logarithmic coordinate. The cyclic sum of $H$ times the
upper shuffle weight is
\[
 \zeta(a)\zeta(b)\zeta(c)
 \sum_{\rm cyc}(\wp(a)-\wp(b))\zeta(1/c)=0.
\]
Indeed $\zeta(1/x)$ belongs to the span of $1,\wp,\wp'$ since
its sole pole has order three at the identity. For $\wp'$ the
identity is collinearity of the three points with $abc=1$ in
the plane cubic model. The first two terms telescope.
Multiplying $H$ by the symmetric function in local frames
\[
 \frac{[uvw\,\theta(u/v)\theta(v/w)\theta(w/u)\theta(uvw)]^2}
      {\prod_{x=u,v,w}\prod_{p\in P}\theta(x/p)}
\]
gives, up to a nonzero scalar,
$B(u,v,w)/\prod_{x=u,v,w}\prod_{p\in P}\theta(x/p)$.
Here one uses
$\wp(a)-\wp(b)\propto b\theta(a/b)\theta(ab)/
(\theta(a)^2\theta(b)^2)$, which follows by comparing zeros
and the leading double pole. This eliminates every moving pole.
The result has multiplier $s^{-1}$ in each argument. Interpolation
by principal parts in the three variables in succession gives
the displayed coefficients, since the basis section at $p$ is
$p_{z_p}(u)=\theta(su/p)\theta(1/p)/
(\theta(u/p)\theta(s/p))$.

Finally choose an ordered triple with
$u/v=Q$, $v/w=1/t$, $w/u=s$ and generic common scale.
The displayed test tensor does not vanish there. Any quadratic
kernel in either adjacent pair vanishes there, since
$\zeta(\alpha)\ne0$ and $\zeta(1/\alpha)=0$ for $\alpha\in\sg$.
One can avoid the individual poles of every term in a purported
finite quadratic reduction by the choice of scale.
\end{proof}

\paragraph{Trigonometric check.}
At $\omega=0$ put $P_0(x,y)=\prod_{\alpha\in\sg}(x-\alpha y)$
and $\kappa=\prod_{\alpha\in\sg}(1-\alpha)$. After removing
$(1-uvw)^2$, the numerator reduces to
\begin{align*}
 v(v^2-uw)P_0(u,w)
 &=\kappa(uvw)^2\left(\frac vw+\frac vu-\frac uv-\frac wv\right)\\
 &\quad -(uvw-w^3)P_0(u,v)-(uvw-u^3)P_0(v,w).
\end{align*}
Expand the cubic $P_0$ using $\prod\alpha=1$. The last two
summands are adjacent quadratic relations because their prefactors
are symmetric in the respective pairs and
$P_0(x,y)\zeta_0(x/y)+P_0(y,x)\zeta_0(y/x)=0$ for
$\zeta_0=\zeta|_{\omega=0}$. This exhibits the ordinary toroidal
Serre polynomial in the convention of \cite[\S2]{RepKO}.

\subsubsection{Why lengths two and three suffice}\label{rp:toroidal:local}
The comparison with the one-loop shuffle algebra is local near each
unordered tuple. We first specify the module equality that we will
complete. All blocks below consist of consecutive positions in a word.

\begin{shufflelemma}[The one-loop shuffle kernel under flat base change]
Let $Q',t'$ be algebraically independent over $\mathbb Q$, put
$F=\mathbb Q(Q',t')$, and write
\[
 A_m=F[x_1^{\pm1},\ldots,x_m^{\pm1}],\qquad R_m=A_m^{S_m},
 \qquad
 Z(x)=\frac{1-Q'x}{1-x}(t'-x)\left(1-\frac{Q'}{t'x}\right).
\]
For a block $I\subset[1,m]$ let $K_I$ be the kernel of the
$R_m$-linear map
\[
 T_I:A_m\longrightarrow A_m,\qquad
 T_I(a)=\operatorname{Sym}_I\!\left[
 a\prod_{\substack{i<j\\i,j\in I}}Z(x_i/x_j)\right],
\]
where the sum permutes only the variables in $I$. Then
\[
 K_{[1,m]}=\sum_{\substack{I\ \mathrm{consecutive}\\ |I|=2,3}} K_I
 \qquad\text{inside } A_m .
\]
This equality of finite $R_m$-modules holds for the kernels of the
base-changed maps over any flat $R_m$-algebra. In particular it holds
after extending scalars to $\C$ and completing at any unordered tuple
of nonzero complex numbers, including tuples with repetitions.
\end{shufflelemma}
\begin{proof}
The only possible poles on the torus are simple diagonals.
Clearing the block Vandermonde gives an alternating numerator, so
$T_I(a)$ is Laurent polynomial. The ring $A_m$ is finite over the
Noetherian ring $R_m$. Every block kernel is the tensor product
over $F$ of the kernel in its own variables and the Laurent ring
in the remaining variables.

For the Jordan quiver take $q=1/Q'$ and $t_e=1/t'$ in
\cite[(1.4), (2.3)]{RepNSS}. Identify the word of modes
$e_{d_1}\cdots e_{d_m}$ in the free algebra with
$x_1^{d_1}\cdots x_m^{d_m}$. The degree-$m$ shuffle map is then
$T_{[1,m]}$. By Negu\c{t}, Sala and Schiffmann
\cite[Theorem~3.8, equivalently Theorem~1.5]{RepNSS}, its kernel
is the degree-$m$ part of the two-sided ideal generated by the
quadratic relations and the cubic relations of their quotient (3.10).
Each insertion of a defining relation lies in the corresponding
$K_I$. Conversely, every element of $K_I$ dies under full
symmetrization. Indeed the factors joining a consecutive block to
an outside variable are symmetric in the block, so one can sum over
the block first. This proves the equality inside the finite module.
Flat base change preserves each kernel sequence and the image of
the finite direct sum of block kernels. Field extension is flat,
as is completion at a maximal ideal of the resulting Noetherian
symmetric ring.
\end{proof}

\paragraph{Transport to the elliptic curve.}
For the positive half fix a nonempty affine open $U\subset E$
trivializing $\LL$. Write $A=\Gamma(U^m,\mathcal O)$ and
$R=A^{S_m}$. In this frame the input lies in $A$. For each block
use the elliptic factor $\zeta$ in place of $Z$, with target
\[
 \Gamma\!\left(U^m,\mathcal O\!\left(
      3\sum_{\substack{i<j\\i,j\in I}}\Delta_{ij}\right)\right),
 \qquad \Delta_{ij}=\{u_i=u_j\}.
\]
Both modules are finite over $R$ by finiteness of
$U^m\to\Sym^m U$. The pole bound applies to the output.
The input has no poles on moving diagonals, translated or otherwise.
As above the sum of the block kernels lies in the full kernel.

Complete at an unordered tuple in $\Sym^m U$. The ordered algebra
splits into the completed local rings at the distinct orderings, with
the stabilizers acting on the repeated coordinates. Match the distinct
points of the tuple to points of $\C^\times$ as follows. Choose a
representative in each $\langle Q,t\rangle$-orbit that occurs, and
send its translates by $Q^i t^j$ to the translates by $(Q')^i(t')^j$
of a new representative. Use different image orbits for different
source orbits. The nonresonance condition
$Q^i t^j\in\omega^\Z\Rightarrow i=j=0$ makes this consistent.
Identify the formal coordinates $u=u_0e^z$ and $u'=u'_0e^z$.
This identification is equivariant for permutations and therefore
identifies the completed invariant rings as well.

For $x'=u'/v'$ the simple zeros of $Z(x')$ at $1/Q',t',Q'/t'$
match the three zeros of $\zeta(u/v)$. At coincidence $Z$ has
a simple pole and $\zeta$ a triple pole. Consequently
\[
 C(u,v)=\frac{(1-x')(1-1/x')\,\zeta(u/v)}{Z(x')}
\]
is a unit on each ordered formal chart, after cancellation of the
matching divisors. The product of the factors $(1-x')(1-1/x')$
over a block is block-symmetric and a nonzero divisor on each
component. Multiplication of the output by this product leaves
its kernel unchanged even at a repeated point.

Multiplication of the input by $\prod_{i<j}C(u_i,u_j)$ now carries
the elliptic full kernel to the trigonometric one. The same map
identifies every consecutive block kernel, since the factors with
an external index multiply to a symmetric unit in the block.
The lemma gives equality on each completion. The quotient of the
full kernel by the sum of the block kernels is finite over $R$,
so vanishing of all its completed stalks implies it is zero.

On the affine open, the block kernel again tensors with the regular
functions in the remaining variables. Every test tensor is a finite
sum of exterior products of one-variable meromorphic sections.
Shrinking $U$ removes their finitely many coordinate poles, of
arbitrary finite orders. Taking the union gives the desired
meromorphic statement. Reversing the variables and using $\LL^{-1}$
proves it for the negative half. The proof uses the entire cubic
kernel, without requiring one choice of six probes to generate it.

\subsubsection{Normal order and detection by particles}\label{rp:toroidal:pbw}
The issue in normal order is whether relations involving both signs
can force further relations among the Cartan jets or within one
sign. Unchanged rows provide independent tests of the Cartan variables.

\begin{lemma}\label{rp:toroidal:jets}
Let $B=r$ or $g$. Fix finitely many distinct $v_i\in E$ and
jet orders $b_i\ge0$. For $l\ge\sum_i(b_i+1)$, the jets at these
points of $\prod_{a=1}^l B(v/X_a)$ are Zariski dense in the
product of the groups of invertible truncated series.
\end{lemma}
\begin{proof}
Work at generic points and use local logarithms of the jets.
The columns of the Jacobian in $\log X_a$ are evaluations, up
to sign, of the functions
\[
 (v\partial_v)^j\log B(v/X)\big|_{v=v_i},
 \qquad 1\le j\le b_i+1 .
\]
These are meromorphic functions of $X$. A relation at the largest
order $j$ would give a relation between translates of the divisor
of $B$ by comparing coefficients of poles of order $j$. In the
$X$ variable the divisor of $B(v_i/X)$ is the translate by $v_i$
of a nonzero finite divisor supported on $\langle Q,t\rangle$.
On each coset convolution by that divisor is injective on finite
complex linear combinations of points, since
$\C[\Z^2]$ is a domain. Descending induction gives independence.
Evaluation at sufficiently many generic points therefore has full
rank. Exponentiation and passage from logarithmic to ordinary
Taylor coefficients are locally invertible at a unit.
\end{proof}

\begin{proof}[Proof of Theorem~\ref{rp:toroidal:main}]
Move the moments to the left. Commute the Cartan coefficients to
the middle by \eqref{rp:toroidal:cartan} and its reverse, expanding in the
jet variable. Each exchange of a lower with an upper generator
in \eqref{rp:toroidal:res} produces the ordered pair and a term with two fewer
root letters. Thus the indicated tensor spaces span by
Section~\ref{rp:toroidal:local}. The same exchanges move inverse evaluations
in the localized algebra.

Suppose a nonzero linear combination of normal tensors acts by
zero. Choose a nonzero bidegree $(p,q)$ of maximal total length
$p+q$. In sufficiently large rank select $p$ distinct rows to
raise once and $q$ other rows to lower once. To reach this
endpoint at the chosen length every step is forced up to order
inside each sign. Shorter words and other bidegrees cannot contribute.

The coefficient on a simple normal tensor is, up to a common
nonzero factor,
\[
 A(y_+,y_-)\,
 (\Sf_p^+ f)(V_I)\,
 P\bigl(K_{\mu-e_J}\bigr)\,
 (\Sf_q^- h)(V_J/Q),
\]
where $I,J$ are the raised and lowered indices, $P$ is the Cartan
polynomial, $e_J=\sum_{j\in J}e_j$, and moments are evaluated at
the output. The common factor includes the translation. This follows
from the adjacent path comparison of Section~\ref{rp:toroidal:particles},
first for the lower moves and then for the upper moves. The Cartan
acts at the intermediate signature. For fixed edge labels the
unchanged rows vary its jets densely by Lemma~\ref{rp:toroidal:jets}, since
the moved rows contribute fixed invertible jets. The edge labels
vary freely as the anchors vary at fixed signature. Finally vary the
total degree and $\xi$ to obtain the dense set of moment pairs of
Section~\ref{rp:toroidal:moments}. These independent evaluations separate the
normal tensors, a contradiction. The same proof works with the
moments omitted and with any finite set of inverted evaluations.
\end{proof}

\begin{corollary}\label{rp:toroidal:support}
All four algebras are domains. For each nonzero element $a$ there
exists $N_0(a)$ such that the ordered action of $a$ with generic
anchors is nonzero for \emph{every} $N\ge N_0(a)$. If its maximal
root length is positive, its support contains at least two
distinct shifts in every such rank. An element supported
only at shift zero in all sufficiently large ranks belongs to the
diagonal algebra generated by the moments and Cartan coefficients
present, including the allowed inverses.
\end{corollary}
\begin{proof}
Choose a nonzero top bidegree $(p,q)$ in the normal form of $a$.
For each Cartan evaluation point $v_i$ occurring in this component
let $b_i$ be the highest jet order used, counting an inverse
evaluation as order zero. We can take
\[
 N_0(a)=p+q+\max\left\{1,\sum_i(b_i+1)\right\}.
\]
For every $N\ge N_0(a)$, Lemma~\ref{rp:toroidal:jets} applies to the
unchanged rows. The proof of Theorem~\ref{rp:toroidal:main} therefore
gives a generically nonzero coefficient for every choice of disjoint
moved rows. If $p+q>0$, exchanging a moved row with an unused one
gives a second shift. This proves the diagonal assertion as well.

For nonzero $a,b$ choose $N\ge\max\{N_0(a),N_0(b)\}$, so both
images are nonzero in this rank. Use constant frames on the cover
and suppress the common auxiliary translation, which is determined
by the endpoints. By the density argument above we may treat the
$V_i,y_+,y_-$ as independent. An upper step sends
$(V_i,y_+,y_-)$ to $(QV_i,Qy_+,Q^{-1}y_-)$, and a lower step
acts inversely. Since these shifts commute, both images lie in one
skew Laurent algebra over the field of meromorphic functions.
In any translation-invariant total order the leading shifts add
and the leading coefficient is a product of two nonzero functions,
one translated. Thus $ab\ne0$. Varying the order also shows that
the convex hulls of the shift supports add under multiplication.
\end{proof}
\par\endgroup

%% file: sections/rep-finite-kernel.tex
\subsection{The kernel at fixed particle number}\label{rep:finite-kernel}
\begingroup
\newcommand{\C}{\mathbb C}
\newcommand{\Z}{\mathbb Z}
\newcommand{\Sym}{\operatorname{Sym}}
\newcommand{\Spec}{\operatorname{Spec}}
\newcommand{\Div}{\operatorname{div}}
\newcommand{\gr}{\operatorname{gr}}
\newcommand{\Ov}{\mathcal O}
\newcommand{\A}{\mathcal A}
\newcommand{\HH}{\mathcal H}
\newcommand{\ds}{\mathcal D}
\newcommand{\ev}{\operatorname{ev}}
\newcommand{\Bn}{\mathcal B}
\newcommand{\ordact}{\rho^{(N)}}
Keep the elliptic curve and the independence of $Q,t$ of
Section~\ref{rep:threefactors}. Write $\ordact$ for the ordered
action~\eqref{rp:toroidal:action} at fixed $N$, with the anchors
varying independently. This superscript counts rows. The subscripts
on $\rho_2,\rho_3$ in Theorem~\ref{rep:pairing} label the ovals.
The distinction matters because a specialization to dominant weights
fixes the relative anchors and can put a test function at a pole.

In two particles the Cartan current records the unordered pair of
positions $D=[X]+[Y]$ through $K_D(v)=r(v/X)r(v/Y)$. If a root
operator moves one point, the ratio of the outgoing and incoming
currents records exactly that move. We show that this description
accounts for all the relations introduced by fixing the number of
particles. The issue is to retain the multiplicities when several
points coincide.

Let $M=\operatorname{Mer}(E)$ as before. Put
$\Bn_N=(M^{\otimes N})^{S_N}$ and $\Bn_0=\C$, with tensor products
over $\C$. These are finite sums of separated functions with poles
allowed at fixed points of the individual curves. For
$D=\sum_{i=1}^N[V_i]$ define
\begin{equation}\label{rep:fixed-eval}
 K_D(v)=\prod_{i=1}^N r(v/V_i),\qquad
 \ev_N:\HH\longrightarrow\Bn_N,\qquad
 K_v^{[j]}\longmapsto [\epsilon^j]K_D(ve^\epsilon).
\end{equation}
The brackets extract a Taylor coefficient. Write $I_N=\ker\ev_N$.

\begin{theorem}\label{rep:fixed-kernel}
Work over $\C$ at the fixed parameters above, with independent
anchors and diagonal coefficients in $\Bn_N$. Test the finite
shift coefficients as meromorphic identities in the ordered
variables before any specialization. For every $N\ge1$ the Cartan
values alone generate the full diagonal ring of separated
symmetric functions, and the additional relations
for the ordered action are generated by the Cartan ideal. More precisely,
\begin{equation}\label{rep:fixed-result}
 \ev_N\big(\C[K(v):v\in E]\big)=\Bn_N,\qquad
       \ker\ordact=\A I_N\A.
\end{equation}
For $\ds$, $\A^\times$ and $\ds^\times$ the kernel is the two-sided
ideal generated by the same $I_N$ in the respective algebra.
\end{theorem}

The theorem concerns the family of independent rows. Restricting
a meromorphic identity to a translated diagonal where it is regular
preserves the identity. Injectivity of the induced action after
such a restriction would require a separate proof.

We first describe $I_N$ in the original Cartan generators. We next
recover the diagonal ring and the scheme of single moves. The last
part of the proof filters the shuffles by the numbers of consecutive
moves on each row. We work throughout with finite sums of finite words.

\subsubsection{Three evaluations for two particles}
For $a,b\in M$ put
\[
 \langle a,b\rangle=\tfrac12\big(a(X)b(Y)+a(Y)b(X)\big),\qquad r_v(X)=r(v/X).
\]
Then $K_D(v)=\langle r_v,r_v\rangle$. Symmetric bilinearity,
$\langle 1,1\rangle=1$ and the rule
\[
 \langle a,b\rangle\langle c,d\rangle
 =\tfrac12\big(\langle ac,bd\rangle+\langle ad,bc\rangle\big)
\]
present $\Bn_2$, since they reduce every product to a symmetric tensor.
With $\tau(a)=a(X)+a(Y)$ the corresponding trace identity reads
\[
 \tau(a)\tau(b)\tau(c)=\tau(ab)\tau(c)+\tau(ac)\tau(b)+
 \tau(bc)\tau(a)-2\tau(abc).
\]

\begin{proposition}\label{rep:fixed-degree}
Three generic values of $K_D$ in two particles satisfy a single
irreducible relation of multidegree $(4,4,4)$, unique up to a scalar.
In $N$ particles the relation among $N+1$ generic values has degree
$2^N$ in each variable.
\end{proposition}
\begin{proof}
The divisor of the whole function determines $D$. In fact, writing
$[x]*[y]=[xy]$, we have
\begin{equation}\label{rep:fixed-div}
 \Div K_D=D*\big([1/t]+[t/Q]-[1]-[1/Q]\big).
\end{equation}
On each orbit of $Q,t$ this is multiplication by a nonzero Laurent
polynomial in two independent variables, hence injective on finite
sums. The argument also works after extension of the ground field.

For fixed $v$, the function $r_v$ on the particle curve has degree
two, with poles $v,Qv$ and zeros $tv,Qv/t$. In two particles each
fiber equation $r_v(X)r_v(Y)=k$ defines a pencil of class
$2H_1+2H_2$ on $E^2$, where $H_i$ denotes a coordinate fiber.
Its base points pair a zero with a pole. Choose two evaluations with
disjoint sets of zeros and poles. Two generic fibers intersect in
eight points, all away from the base points and the diagonal. Passing
to the symmetric square leaves four points.

In general choose $N$ evaluations with pairwise disjoint sets of
zeros and poles. On $E^N$ the intersection number is
$(2\sum_i H_i)^N=2^N N!$. If $k>0$ equations are indeterminate,
at least $2k$ coordinates are fixed. The other $N-k$ values cannot
be generic on a locus of dimension at most $N-2k$. Thus a generic
intersection misses the base loci. Away from them the generic
fiber is finite or empty by dimension. The positive intersection
number rules out the empty case. The fiber is reduced by generic
smoothness and avoids the diagonals. The quotient by $S_N$ leaves
$2^N$ points.

Over the geometric generic point these sheets give distinct functions
of $v$ by~\eqref{rep:fixed-div}. A further generic evaluation separates
them, since each difference has only finitely many zeros. Thus the map
to the irreducible hypersurface of $N+1$ values is birational. Omitting
any coordinate has degree $2^N$, which gives the asserted degrees.
\end{proof}

\subsubsection{Determinant relations for values and jets}
\label{rep:fixed-det}
For a finite list of distinct Cartan monomials put
\[
 \begin{aligned}
 m_\alpha&=\prod_{v,j}(K_v^{[j]})^{a_{\alpha vj}},
 & n_v&=\max_\alpha\sum_j(j+1)a_{\alpha vj},\\
 P&=\sum_v n_v([v]+[Qv]),& d&=\deg P.
 \end{aligned}
\]
If $d=0$ only the constant monomial occurs. Otherwise choose $d$
distinct points $P_i$ outside the support of $P$ with
$\sum_i[P_i]\not\sim P$. Make one row for each weakly increasing
$N$-tuple of indices by setting
\begin{equation}\label{rep:fixed-matrix}
 C_{(i_1,\dots,i_N),\alpha}=
 \prod_{v,j}\left( [\epsilon^j]\prod_{b=1}^N
          r(ve^\epsilon/P_{i_b})\right)^{a_{\alpha vj}} .
\end{equation}
Choose a nonsingular submatrix $C_{J,L}$ of maximal size.

\begin{proposition}\label{rep:fixed-generators}
As the finite lists vary, $I_N$ is generated by the polynomials
\begin{equation}\label{rep:fixed-minors}
 \det\begin{pmatrix}
 C_{J,L} & C_{J,\beta}\\
 (m_\alpha)_{\alpha\in L} & m_\beta
 \end{pmatrix},\qquad \beta\notin L.
\end{equation}
The evaluation points $v$ in the monomials can be arbitrary.
\end{proposition}
\begin{proof}
Differentiation $j$ times raises a simple pole to order at most $j+1$.
By the exterior product formula the evaluated monomials lie in
$(H^0(E,\Ov(P))^{\otimes N})^{S_N}$. Evaluation on the $d$ points
is an isomorphism in one variable. Riemann-Roch gives dimension $d$,
and a nonzero section vanishing on all of them would give the excluded
linear equivalence. Tensor and take invariants. Thus the column
dependences in~\eqref{rep:fixed-matrix} are exactly the functional
dependences. Expansion in the pivot columns gives~\eqref{rep:fixed-minors},
and every polynomial involves a finite list.
\end{proof}

For example, in two particles take all monomials
$\prod_{j=1}^3 K(v_j)^{\alpha_j}$ with $0\le\alpha_j\le4$.
Here $d=24$ and the matrix has $300$ rows and $125$ columns.
Proposition~\ref{rep:fixed-degree} gives rank $124$ for generic $v_j$.
Using any $124$ independent rows in~\eqref{rep:fixed-minors} gives
the quartic in each of the three values.

\subsubsection{Reconstruction of the diagonal ring}
\label{rep:fixed-graph}
Write $\Bn_N$ as the union of the coordinate rings of $\Sym^N U$ for cofinite
affine opens $U\subset E$. Indeed a finite sum of separated functions has only
fixed coordinate poles, and regular functions on $U^N$ are tensors. Taking
invariants gives the assertion. In particular $\Bn_N$ is a localization of any
such affine ring by products $\prod_i h(V_i)$ for nonzero regular $h$ on $U$.
It retains the diagonals. For instance $r(X/Y)$ has a moving pole and is
excluded even from $M\otimes M$.

\begin{lemma}\label{rep:fixed-values}
Every element of $\Bn_N$ is a polynomial in the $K_D(v)$.
In particular this holds for all Taylor coefficients and inverse values.
\end{lemma}
\begin{proof}
For a finite set $F\subset E$ of at least $4N+1$ distinct points, put
$B_F=\C[K_D(v):v\in F]$. Take the reduced graph closure of the rational
evaluation map in $\Sym^N E\times\Spec B_F$. The projection to $\Spec B_F$ is
proper and onto. In local frames write $K_D=A_D/B_D$ with
\[
 A_D=\prod_{x\in D}\theta(tv/x)\theta(Qv/(tx)),\quad
 B_D=\ell^N\prod_{x\in D}\theta(v/x)\theta(Qv/x).
\]
These sections have degree $2N$ in $v$ and identical multipliers. On a fiber
with values $k_v$, the equations $A_D(v)=k_vB_D(v)$ persist even at common
zeros. For two points $D,D'$ of this fiber, $A_DB_{D'}-A_{D'}B_D$ has degree
$4N$ and vanishes on $F$. It is zero. Equation~\eqref{rep:fixed-div} gives
$D=D'$.

\paragraph{The infinitesimal test}
For a vertical tangent, $\delta A_D\,B_D-A_D\,\delta B_D$ has degree $4N$ as
well, since the derivatives of the common multipliers cancel. It vanishes on
$F$, so $\delta\log K_D=0$. At a point $x$ of multiplicity $m$ describe a
tangent by the polynomial in a local logarithmic coordinate $z$,
\[
 z^m+\varepsilon\sum_{j=1}^m c_{x,j}z^{m-j},\qquad \varepsilon^2=0 .
\]
Each translated zero or pole contributes $\pm\sum_j c_{x,j}z^{-j}$ to the
principal part in the translated coordinate. This follows by factoring off the
local unit before multiplying over the moving roots. Thus~\eqref{rep:fixed-div}
applied to each $\sum_x c_{x,j}[x]$ gives zero. Every coefficient vanishes. The
graph is a closed subscheme of the product, so this excludes every vertical
tangent. The closed fibers are single reduced points. The proper projection is
quasi-finite, hence finite, and Nakayama's lemma applied to the cokernel of the
map of coordinate rings gives an isomorphism. Injectivity follows from
dominance.

\paragraph{Allowing any prescribed fixed poles}
To exclude a point $x$ from the divisor, include in $F$ the points $x
t^i(Q/t)^j$ for $i,j\ge0$, $i+j<N$. If $x$ occurs, $B_D(x)=0$ forces a row at
$tx$ or $Qx/t$. Repeat along this path. Independence gives $N+1$ distinct rows,
an impossibility. Do this for every point of $E\setminus U$. The graph then
maps to $\Sym^N U$, so every regular function there belongs to $B_F$. This
proves the assertion.
\end{proof}

\subsubsection{One move and ordered paths}\label{rep:fixed-path}
Pass to $\overline{\A}=\A/\A I_N\A$ and filter by the total number of root
letters. Cartan functions have degree zero. The ordered action factors through
this quotient, so its degree-zero ring is precisely $\Bn_N$. Use meromorphic
frames of the test lines, which identify each one-letter test space with $M$.
For both signs we use the \emph{source} $x$. Thus the test section on a lower
edge is evaluated at $x/Q$, in accordance with the lower-endpoint convention
in~\eqref{rp:toroidal:action}.

\paragraph{The edge equation as an identity of divisors}
Place $D$ on the right of a letter and $D'$ on the left. An upper letter takes
the form $b' E(f)b$, where $b',b\in \Bn_N$. Its coefficient space is spanned by
the image of $\Bn_N\otimes M\otimes \Bn_N$. The exchange factor
$g(u)=r(u/Q)/r(u)$ imposes
\[
 K_{D'}(v)r(v/x)=K_D(v)r(v/(Qx))\qquad(v\in E).
\]
At fixed $v$ both one-variable factors are units in $M$. The two sides evaluate
the degree-$(N+1)$ Cartan current. By Lemma~\ref{rep:fixed-values}, equality of
all evaluations imposes the diagonal ideal of $\Bn_{N+1}$, since differences of
algebra generators generate that ideal. Thus
\begin{equation}\label{rep:fixed-edge}
 D'+[x]=D+[Qx],\qquad
 D=[x]+D_0,\qquad D'=[Qx]+D_0.
\end{equation}
The sections $x,Qx$ are disjoint. Restriction to $x$ gives inclusion in $D$,
and effective Cartier divisor subtraction gives a unique $D_0$. This works over
nonreduced bases by monic polynomial division on the curve. The same argument
for $F$ gives~\eqref{rep:fixed-edge} with $Q^{-1}$ replacing $Q$.

\paragraph{Ordered paths}
For a word, insert arbitrary Cartan functions at every cut. Multiplication
gives a linear map from the coordinate ring with all intermediate divisors and
sources, factoring through~\eqref{rep:fixed-edge} at every step. Indeed
multiplying any edge equation by a pure tensor amounts to changing test
functions and adjacent Cartan factors. The resulting fiber product describes
ordered paths. In particular the kernel of restriction to paths maps to zero.

In rank two, after an upper move from $x$ the second upper move
has source $Qx$ or the unused point $y$. In the second case
$D=[x]+[y]$. We next impose this constraint with multiplicities,
even when the two possibilities coincide.

\subsubsection{Columns of distinct moves}\label{rep:fixed-columns}
For $\sigma=\pm1$ put $q=Q^\sigma$, $T=t^\sigma$, and use
\[
 \zeta_\sigma(z)=\zeta(z^\sigma),\qquad
 \zeta(z)=\frac{\theta(Qz)\theta(z/t)\theta(tz/Q)}{\theta(z)^3},\qquad
 b_*(z)=\frac{\theta(Qz)\theta(Q/z)}{\theta(z)\theta(1/z)} .
\]
The zeros of $\zeta_\sigma$ are $q^{-1},T,q/T$, with a triple pole at $1$. The
symmetric function $b_*$ has a double pole at $1$ and simple zeros at
$Q^{\pm1}$. Theorem~\ref{rp:toroidal:main} identifies the same-sign space in
degree $a$ with the image of
\begin{equation}\label{rep:fixed-shuffle}
 A\longmapsto \sum_{\pi\in S_a}
 A(x_{\pi(1)},\ldots,x_{\pi(a)})
 \prod_{i<j}\zeta_\sigma(x_{\pi(i)}/x_{\pi(j)}),\qquad A\in M^{\otimes a}.
\end{equation}
The input order is the written word, so the rightmost letter acts first.
Replacing all lower labels by their sources does not affect ratios.

\begin{lemma}\label{rep:fixed-column}
For any $c\in \Bn_a$ the following function is a shuffle
in~\eqref{rep:fixed-shuffle}. We call it a column of height $a$.
\begin{equation}\label{rep:fixed-column-eq}
 c(x_1,\ldots,x_a)\,\mathcal V_a(x_1,\ldots,x_a),\qquad
 \mathcal V_a=\prod_{i<j} b_*(x_i/x_j).
\end{equation}
The empty column is the unit.
\end{lemma}
\begin{proof} At $a=2$ the factor $b_*(x_1/x_2)$ kills the move along a string
$(x,Q^{\sigma}x)$. More generally a column vanishes whenever it contains
consecutive points of one such string at otherwise generic coordinates. We need
specific local representatives of~\eqref{rep:fixed-column-eq} to control
simultaneous coincidences.

The ordered ring $M^{\otimes a}$ is finite over $\Bn_a$ by the finite symmetric
quotient and localization. Both are Noetherian. Allowing bounded diagonal poles
in the target still gives a finite module, by twisting on the ordered space and
taking the finite pushforward. We can test image membership after faithfully
flat local extension and completion. More precisely, at any maximal ideal
extend the ground field to an algebraic closure of the residue field, localize
at the resulting rational point and complete. The resulting map from the
original local ring is faithfully flat. The ordered finite cover then splits
into summands indexed by the distinct orderings of the centers, retaining every
repeated center.

Within each orbit write a center as $Q^it^j x_0$. In chronological order use
decreasing $2i+j$ for upper moves and increasing $2i+j$ for lower moves. In the
written word the order is reversed. For $i<j$ the ratio
$b_*(x_i/x_j)/\zeta_\sigma(x_i/x_j)$ is regular on this ordered summand. The
ordering avoids the two zeros $T,q/T$ of the denominator, the zero at $q^{-1}$
cancels, and the ratio vanishes at coincidence.

On this summand use $c\prod_{i<j}(b_*/\zeta_\sigma)(x_i/x_j)$ divided by the
stabilizer order, and zero elsewhere. Exactly the stabilizer contributes
to~\eqref{rep:fixed-shuffle} at the chosen ordering. This
proves~\eqref{rep:fixed-column-eq} locally and hence globally.
\end{proof}

Consider a positive column of height $a$ and a negative one of height $b$,
acting first on the input. Write $U,W$ for their unordered divisors of sources,
and $D$ for the initial divisor of degree $N$. In the associated graded algebra
the two signs commute.

\begin{lemma}\label{rep:fixed-first}
Multiplying the two columns by a coefficient in $\Bn_a\otimes \Bn_b\otimes
\Bn_N$ means distributing a sum of pure tensors across the two tests and the
right Cartan factor. The result vanishes in $\gr\overline{\A}$ whenever the
coefficient belongs to the ideal of
\begin{equation}\label{rep:fixed-fit}
                  D\ \ge\ U+W.
\end{equation}
In particular the result is zero for $a+b>N$. At $a+b=N$ the entire input divisor is specified.

\end{lemma}
\begin{proof} Keep the ordered tests in a finite module so that completed
representatives can be used without assuming a new action on the algebra. Put
\[
 R=\Bn_a\otimes \Bn_b\otimes \Bn_N,\qquad
 P=M^{\otimes a}\otimes M^{\otimes b}\otimes \Bn_N .
\]
Map $P$ linearly to words in the associated graded algebra. Quotient $P$ by the
sum of the following $R$-submodules.
\begin{enumerate}\setlength{\itemsep}{1pt}\setlength{\topsep}{1pt}
\item The two internal shuffle kernels in~\eqref{rep:fixed-shuffle}, tensored with the other factors.
\item For each chronological interleaving preserving the order within each
sign, the kernel of restriction of the tests and $D$ to the ordered path scheme
of Section~\ref{rep:fixed-path}.
\end{enumerate}
These are submodules by symmetry for the shuffles and by pullback for paths.
Each maps to zero, since changing the interleaving changes only shorter terms.
The quotient is finite over $R$. A lift of $\mathcal V_a\mathcal V_b$ defines a
class independent of the two internal choices. It suffices to prove that the
ideal of~\eqref{rep:fixed-fit} kills this class in the finite quotient.

\paragraph{A separate interleaving at each center}
Complete as in Lemma~\ref{rep:fixed-column} and use its ordered representatives
for both signs. The path scheme is finite over the initial divisor since each
step selects a point of the universal divisor of degree $N$. Thus it too splits
into local factors after this base change, and flatness preserves the
restriction kernels. Fix a source center $x$. All upper departures from $x$
precede any upper arrival from $x/Q$. All lower departures from $x$ precede any
lower arrival from $Qx$. Interleave the two prefixes ending with the last
departure from $x$ in each list, using an empty prefix when necessary. No point
can arrive at $x$ during this combined prefix.

By~\eqref{rep:fixed-edge}, on this path component the monic polynomial of $D$
at $x$ is the product of the local factors of \emph{all} those departures and
the remaining monic polynomial. Thus all coefficients of the remainder for
division by the local polynomial of $U+W$ vanish, even over a nonreduced base.
If there are too few points this component is empty. We can choose
a different interleaving at each $x$ because the quotient kills
the restriction kernels for \emph{all} interleavings. Thus each
local remainder ideal kills the same class, even if no single
chronological word works at every center. These ideals together
define~\eqref{rep:fixed-fit}, so they annihilate the class. Flat descent proves
the lemma.
\end{proof}

\begin{example}
Set $E_v(f)=E(r_v f)$ and $F_v(h)=F(r_{v/Q}h)$, using the lower-endpoint
convention. For $D=[X]+[Y]$ we obtain in the quotient
\[
 \begin{aligned}
 E(f)F(h)K(v)-E_v(f)F_v(h)
   &=\sum_{(x,y)=(X,Y),(Y,X)}
   (fh)(x/Q)\,r(y/x)\,r(v/x)\\[-2pt]
   &\hspace{35mm}{}\cdot\big(r(v/y)-r(Qv/x)\big).
 \end{aligned}
\]
By Lemma~\ref{rep:fixed-first} with $a=b=1$, the degree-two difference vanishes
since the two sources exhaust $D$. Charge zero then leaves a Cartan element,
determined by the action on returning paths. Lowering $x$ and raising it back
gives $(fh)(x/Q)r(y/x)$ before the Cartan factors. The difference in
parentheses cancels the pole at $y=x/Q$, and the two residues at $y=x$ cancel
in the sum. Thus the right side lies in $\Bn_2$.

\end{example}
\subsubsection{Restriction to strings}\label{rep:fixed-strings}
Fix a sign and a length $m$. For each partition $\lambda$ of $m$ restrict the shuffle to strings
\[
   (x_i,qx_i,\ldots,q^{\lambda_i-1}x_i),\qquad 1\le i\le \ell(\lambda).
\]
Order partitions in decreasing lexicographic order. At the $\lambda$ step take
shuffles vanishing on every earlier restriction and retain their value on
$\lambda$. This filtration separates shuffles because $(1^m)$ leaves the
variables independent. It is a version of the Gordon filtration of Feigin,
Hashizume, Hoshino, Shiraishi and Yanagida \cite[\S2.2]{RepFHH}. We give the
needed meromorphic calculation.

\paragraph{The leading coefficient}
Let $m_j(\lambda)$ count parts of length $j$ and put
$R_\lambda=\bigotimes_{j\ge1}\Bn_{m_j(\lambda)}$. These are functions of the
starts, symmetric within each length. Use one
column~\eqref{rep:fixed-column-eq} for each column of $\lambda$, with heights
$\lambda'_1,\lambda'_2,\ldots$ in chronological order. The first, largest
column acts on the input. We take the product in reverse order
of the column indices, as operators act from the rightmost factor. Denote the restriction of their product with
multipliers $1$ by $\mathscr H_\lambda$.

\begin{lemma}\label{rep:fixed-leading} The image at the $\lambda$ step is
precisely $\mathscr H_\lambda R_\lambda$. It is already attained by products of
these columns with arbitrary symmetric multipliers and their linear
combinations.

\end{lemma}
\begin{proof} On a string the order of consecutive letters is forced by
$\zeta_\sigma(q^{-1})=0$. Two consecutive letters in one column give
$b_*(q)=0$. Thus each string occupies at most one place in each column, in
chronological order. The $k$ longest strings together have capacity
\[
        \sum_j\min(k,\lambda'_j)=\lambda_1+\cdots+\lambda_k .
\]
This excludes every earlier partition. At $\lambda$ equality for every $k$
forces each string of length $a$ to use precisely columns $1,\dots,a$. The
shuffle product is a sum over allocations to columns. There is one surviving
allocation and its value is generically nonzero.

Up to nonzero constants within strings, $\mathscr H_\lambda$ is the product
over pairs of strings of lengths $a\ge b$ of the functions below. Use $X_i=q^i
x$, $Y_j=q^j y$ for $0\le i<a$, $0\le j<b$.
\begin{equation}\label{rep:fixed-pair}
 \mathscr H_{a,b}(x,y)=
 \prod_{i=j} b_*(X_i/Y_j)
 \prod_{i>j}\zeta_\sigma(X_i/Y_j)
 \prod_{j>i}\zeta_\sigma(Y_j/X_i).
\end{equation}
A symmetric multiplier on column $j$ can give $\sum_{\lambda_i\ge j} f(x_i)$
for any $f\in M$, by undoing $q^{j-1}$. Subtract the corresponding sum for
column $j+1$. The resulting power sums for each exact length generate
$R_\lambda$ by polarization, or by removing repeated indices in products of
sums. Thus the claimed image contains $\mathscr H_\lambda R_\lambda$.

It remains to show that a shuffle $S$ vanishing on all earlier partitions
restricts to a multiple of $\mathscr H_\lambda$ with only fixed coordinate
poles. A symmetrized shuffle has at most a double pole on each ordinary
diagonal. Its possible third order term cancels by transposition. Clear the
double poles before specializing, using local equations for twice every
diagonal. Denote this regularized numerator by $\widetilde S$ locally. We work
away from fixed coordinate poles. Only vanishing orders matter, so changes of
trivialization by units are harmless.

\paragraph{At translates by powers of the shift}
Compare the two strings of~\eqref{rep:fixed-pair}. Put $z=y/x$ and
$L_d=\#\{(i,j):i-j=d\}$. After clearing the same double poles, the order of the
pair factor at $z=q^d$ is
\begin{equation}\label{rep:fixed-orders}
 \begin{cases}
 0 & d=0,\\
 L_{d-\operatorname{sgn}(d)}-L_d & d\ne0 .
 \end{cases}
\end{equation}
Indeed the equal-index factor cancels a double pole at $d=0$ and has zeros at
$d=\pm1$. For $i\ne j$ a triple pole loses two orders and the zero at $q^{-1}$
lies one step farther from $0$. The result is $1$ exactly for $-b\le d<0$ or
$a-b<d\le a$, and $0$ otherwise.

In those intervals the two integer strings $[0,a-1]$ and $[d,d+b-1]$ have
contiguous union of length greater than $a$. Replace the strings by their union
and intersection, omitting an empty intersection. This gives a
lexicographically earlier partition with the same multiset of letters at the
translated diagonal. Its regularized restriction vanishes identically, hence
also on this further specialization. This proves the required order even at
overlaps.

\paragraph{At the two coupling translates}
First impose only the longer string. For $0\le i<a-1$ and a still independent letter $Y$, the triples
\[
             X_i,\ qX_i,\ Y,\qquad Y=T X_i\ \text{or}\ q X_i/T
\]
force a zero of $\widetilde S$. Every ordering has a vanishing pair factor,
since the three forbidden orientations form a directed cycle. The letters are
distinct, and the remaining letters can first be taken generic. For independent
$Y_j$ these divisors are distinct before imposing the shorter string. Their
product therefore divides the numerator. Specializing $Y_j=q^j y$ preserves the
full multiplicities of the factors
\begin{equation}\label{rep:fixed-wheel}
            z=Tq^{i-j},\qquad z=T^{-1}q^{i+1-j}
              \quad(0\le i<a-1,\ 0\le j<b).
\end{equation}
These are exactly the coupling zeros in~\eqref{rep:fixed-pair}. For $i<j$
in~\eqref{rep:fixed-wheel} use the pair $(i,j)$ of~\eqref{rep:fixed-pair}, and
for $i\ge j$ use $(i+1,j)$. This covers all off-diagonal pairs once. No other
divisors occur. Normality on the product of curves gives regularity after
division away from fixed coordinate poles. The exterior product formula puts
the quotient in $R_\lambda$, as required.
\end{proof}

\begin{example}
For three upper moves of shape $(2,1)$, restriction at $(x,qx,y)$ gives
$b_*(x/y)\zeta_\sigma(qx/y)$ up to a constant. The second column recovers
$f(x)$ from $qx$, leaving $f(y)$ in the first-column sum. In rank two
$D=[x]+[y]$ and shape $(1,1,1)$ vanishes by Lemma~\ref{rep:fixed-first}.
\end{example}
\subsubsection{The surviving coefficients}
\begin{proof}[Proof of Theorem~\ref{rep:fixed-kernel}]
Suppose a finite expression acts by zero. At maximal root length move the Cartan
factors to the right. Since the mixed commutator has degree zero, in bidegree
$(p,q)$ we may work in the spanning space
$S_p^+\otimes S_q^-\otimes \Bn_N$ by Theorem~\ref{rp:toroidal:main}.
We assume no independence in the Cartan quotient.

\paragraph{The input divisor and the unused rows}
Order the partition pairs $(\lambda,\mu)$ lexicographically as in
Section~\ref{rep:fixed-strings}. At the first nonvanishing restriction of a
representative the value is
\begin{equation}\label{rep:fixed-coeff}
 \mathscr H_\lambda^+\mathscr H_\mu^-\, f,\qquad
 f\in R_\lambda\otimes R_\mu\otimes \Bn_N .
\end{equation}
Indeed the two finite filtrations split over $\C$. The first columns record
the starts $U,W$. Put $h=\ell(\lambda)+\ell(\mu)$. Imposing $D\ge U+W$
on~\eqref{rep:fixed-coeff} gives
\begin{equation}\label{rep:fixed-tail}
       R_\lambda\otimes R_\mu\otimes \Bn_{N-h} \quad(h\le N),
       \qquad\text{and the zero ring for }h>N.
\end{equation}
Indeed the inverse to adding the unused divisor is subtraction of $U+W$. This
holds for families of effective divisors on a smooth curve. Refining each set
of starts by length is a base change of~\eqref{rep:fixed-fit}, so the ideal is
generated by the pullback of the first-column ideal. Localization is compatible
because a product of one-variable denominators on $D$ factors over the starts
and the unused rows. In particular~\eqref{rep:fixed-tail} is reduced.

\paragraph{Detection and induction}
For $h\le N$ move distinct rows by the positive lengths $\lambda_i$ and the
negative lengths $-\mu_j$. The endpoint has distance $p+q$ in the sum of
absolute values. No shorter word, return, or different bidegree contributes. On
independent generic anchors its coefficient is~\eqref{rep:fixed-coeff}
on~\eqref{rep:fixed-tail} times a common nonzero meromorphic factor. Indeed
along each row only chronological orders survive, and adjacent exchanges of
distinct rows have the shuffle ratio by Section~\ref{rp:toroidal:particles}.
The Cartan on the right sees the initial divisor. The starts and unused rows
vary freely. Thus $f$ vanishes in~\eqref{rep:fixed-tail}.

Write $f=\sum_i a_i b_i$ with $a_i$ in the first-column ideal and
$b_i$ in the ring of~\eqref{rep:fixed-coeff}. Lift $b_i$ by the column
multipliers of Lemma~\ref{rep:fixed-leading}. Opposite signs commute
in the length grade, so both first columns can stand immediately before
the input Cartan. Each $a_i$ depends only on these two sets of starts
and the input, hence kills the product there by Lemma~\ref{rep:fixed-first}.
Subtract these representatives. This removes~\eqref{rep:fixed-coeff} while
retaining all earlier zeros. The same argument applies when $h>N$ using the
unit ideal. Exhaust the finite filtration and then descend in length to the
Cartan case.

For $\ds$ the output moments satisfy $y_+/y_-=Q^{2d}$ as the output degree $d$
varies. These curves are dense in $E^2$ and independent of the row variables,
so the same detection works. Every $K_D(v)$ is a unit of $\Bn_N$, proving the
inverse versions as well.
\end{proof}

\par\endgroup

%% file: sections/rep-coproduct.tex
\subsection{The meromorphic coproduct}\label{rep:coproduct}
\begingroup
\newcommand{\Alg}{\mathcal A}
\newcommand{\Dyn}{\mathcal D}
\newcommand{\Bn}{\mathcal B}
\newcommand{\LL}{\mathscr L}
\newcommand{\Mom}{\mathcal M}
\newcommand{\TT}{\mathscr T}
\newcommand{\Mer}{\operatorname{Mer}}
\newcommand{\Sym}{\operatorname{Sym}}
\newcommand{\Res}{\operatorname{Res}}
\newcommand{\dm}{\Delta_{\rm mer}}
The one-row actions in Section~\ref{rp:toroidal:particles} determine
an order on the particles. We ask which functions one has to adjoin
to the tensor product for the action on a concatenated list to
come from an algebra map. The answer involves only divisors
between different lists. In particular, splitting the rows does
not require separating coincident points \emph{within} a list.

\subsubsection{Two rows and the mixed bracket}
Let $u,v$ be the incoming positions. Suppress the one-row frames
and auxiliary translations in~\eqref{rp:toroidal:action}. The
coefficients for raising the two rows are $f(u),r(v/u)f(v)$,
and those for lowering them are $r(v/u)h(u/Q),h(v/Q)$.
The mixed poles of these expressions are $v=u,u/Q$. Further
translations require the divisors $v=Q^k u$, $k\in\mathbb Z$.
A finite sum of separated one-row functions cannot produce even
the first pole.

The possible poles in a product need not survive in the
commutator. Put $a=fh$. Its return coefficient is
\begin{equation}\label{rep:co-return}
 r(u/v)\big(a(u)-a(v/Q)\big)+
 r(v/u)\big(a(v)-a(u/Q)\big).
\end{equation}
At $v=u$ the two residues cancel. At $v=u/Q$ and $v=Qu$
the corresponding difference vanishes. For different rows the
two orders agree, since the only nontrivial comparison multiplies
$r(v/u)$ and $r(Qv/u)$ in opposite orders. For two blocks with
input divisors $D_A,D_B$, the same return calculation gives
\begin{equation}\label{rep:co-res}
 -\theta'(1)\sum_{w\in\operatorname{poles}(a)}
 \Res_{x=w} a(x)K_{D_A}(x)K_{D_B}(x)\frac{dx}{x}.
\end{equation}
Indeed each return gives the row residues of the product, and the
residue theorem moves them to the fixed test poles. This calculation
is first made with distinct generic poles. It extends as an identity
of meromorphic functions and includes the product rule for jets
at a multiple test pole.

\subsubsection{The tensor product with the mixed poles}
Write $\Alg_n=\Alg/\Alg I_n\Alg$ and use
Theorem~\ref{rep:fixed-kernel} to regard it as the ordered
algebra on $n$ independent rows. Use the diagonal ring $\Bn_n$
of~\eqref{rep:fixed-eval}. Take $\Alg_0=\Bn_0=\mathbb C$ by the
empty list, with $K=1$ and both roots zero.
For an ordered list of block sizes $\pi=(n_1,\ldots,n_s)$, set
\[
 \Bn_\pi^0=\bigotimes_i\Bn_{n_i},\qquad
 \TT_\pi^0=\bigotimes_i\Alg_{n_i}.
\]
Let $\Bn_\pi$ consist of meromorphic functions of the input
positions, symmetric separately in each block, with fixed coordinate
poles and possible poles on
\begin{equation}\label{rep:co-divisors}
 V_j=Q^k V_i,\qquad i,j\text{ in distinct blocks},\quad k\in\mathbb Z.
\end{equation}
Only finitely many divisors occur in any one function. In local
multiplicative lifts this enlarges the diagonal coefficient ring
by allowing the reciprocal equations of the mixed divisors,
locally $1/\theta(Q^{-k}V_j/V_i)$ up to a unit, with arbitrary
finite pole orders. On the symmetric powers we invert the local
product over the two blocks. No new denominator between two
points of a single block is required. Inside the
algebra of finite shifts, let $\TT_\pi$ be generated by $\TT_\pi^0$
and $\Bn_\pi$. For an explicit common ambient algebra, choose a
nonzero meromorphic section $l$ of $\LL$. Use the independent
one-row upper shifts with test $l$ as commuting invertible shifts.
The remaining one-row coefficients on the right are
$(f/l)(V_i)$ and $(hl)(V_i/Q)$ for the upper and inverse shifts.
This absorbs the line factors and keeps track of their translations.
All resulting coefficients belong to the field of meromorphic
functions of the ordered positions. Changing $l$ only changes the
frames.

\begin{lemma}\label{rep:co-base}
Multiplication gives a right module isomorphism
\[
 \TT_\pi^0\otimes_{\Bn_\pi^0}\Bn_\pi
       \ \xrightarrow{\ \sim\ }\ \TT_\pi.
\]
In particular the tensor product on the left acquires its
multiplication from the finite shifts.
\end{lemma}
\begin{proof}
Work first on a product of symmetric powers of a cofinite affine
open $U\subset E$. The incidence divisor between two blocks
is Cartier. On ordered curves its local equation is the product
of the equations of the pairwise diagonals with the indicated
translate. Equivalently it is the resultant of the two local
monic equations. Removing finitely many such divisors is an
affine open immersion, since it is locally a principal open
immersion on the target. Passing to the directed union of the
coordinate rings gives a flat extension $\Bn_\pi^0\to\Bn_\pi$
which is unchanged after tensoring with the ordered function
field. Here one first allows all fixed coordinate poles as in
Section~\ref{rep:fixed-graph}. Thus the injection of $\TT_\pi^0$
into the direct sum of copies of the ordered function field,
one for each shift, remains injective after base change.
The initial injection uses independent variables in the blocks.

To prove closure, mark the incoming point $x$ of an edge in
block $i$. On the universal divisor $x\in D_i$ the outgoing
divisor is $D_i-[x]+[Q^{\pm1}x]$. Pulling a left coefficient
$c\in\Bn_\pi$ back to this incidence scheme adds only fixed
poles and divisors of~\eqref{rep:co-divisors} with translated
exponents. Remove these finitely many divisors from the base.
The marked scheme is closed in the product of the resulting
affine base with $U$. Consequently its regular functions are sums
\[
                     \sum_j c_j(D_1,\ldots,D_s)\phi_j(x),
       \qquad c_j\in\Bn_\pi,\quad \phi_j\in\Mer(E).
\]
The assertion holds on the full universal divisor, including
its multiple points. Absorb $\phi_j$ in the upper test or
$\phi_j(Q\,\cdot)$ in the lower test and put $c_j$ on the right.
This moves every added coefficient through each generator and
proves surjectivity.
\end{proof}

\subsubsection{Splitting a divisor}
For consecutive blocks $A,B$ write $K_A=K_{D_A}$ and
$K_B=K_{D_B}$. In a test on one block a factor from the other
block is evaluated at the lower endpoint of the edge. Thus
$E_B(K_A f)$ uses $K_A(x)$ for an incoming point $x$ in $B$,
whereas $F_A(K_B h)$ uses $K_B(x/Q)$ for $x$ in $A$.

\begin{theorem}\label{rep:co-main}
For independent row anchors and the mixed poles
of~\eqref{rep:co-divisors} there is an injective meromorphic
coproduct with components
$\Delta_{m,n}:\Alg_{m+n}\longrightarrow\TT_{m,n}$, given by
\begin{equation}\label{rep:co-formula}
 \begin{aligned}
 \dm K(v)&=K_A(v)K_B(v),\\
 \dm E(f)&=E_A(f)+E_B(K_A f),\\
 \dm F(h)&=F_A(K_B h)+F_B(h).
 \end{aligned}
\end{equation}
All block refinements induce algebra inclusions
$\TT_\pi\to\TT_{\pi'}$. The coproduct is coassociative under
these inclusions and the empty list is its counit. The same
formulas work with inverted Cartan values. With moments, the
target uses a single copy of $\Mom$ acted on by total charge.
\end{theorem}
\begin{proof}
The marked-divisor argument of Lemma~\ref{rep:co-base} puts both
dressed tests in the target, since their denominators introduce
only mixed divisors. The Cartan formula gives
\[
 \dm K_v^{[j]}=\sum_{a+b=j}K_{A,v}^{[a]}K_{B,v}^{[b]}.
\]
In the common shift algebra the three formulas are exactly the
ordered action on the union. In particular the same-sign shuffle
relations hold also for repeated moves on one row. Equation
\eqref{rep:co-res} verifies the mixed bracket with the displayed
Cartan product. The map on $\Alg$ has kernel precisely
$\Alg I_{m+n}\Alg$ by Theorem~\ref{rep:fixed-kernel}. Indeed
$K_{D_A+D_B}=K_AK_B$, and the union of the two lists has
independent anchors. This proves descent and injectivity.

Splitting a block preserves every previously allowed pole.
Applying the argument to that block embeds the old algebra in
the new one with unchanged shift coefficients. For three blocks
either order of splitting gives
\begin{align*}
 E_A(f)+E_B(K_A f)+E_C(K_AK_B f),\\
 F_A(K_BK_C h)+F_B(K_C h)+F_C(h).
\end{align*}
Cartan multiplication is associative, proving the claim. For the
empty block the mixed relation is the sum of residues of $fh$.
The inverses belong to the diagonal rings.

For $\Dyn$ use $\Mom\otimes\TT_\pi$ with multiplication
\[
 (a\otimes W)(b\otimes Z)=a\,\sigma^{\deg W}(b)\otimes WZ
\]
for homogeneous $W$. The moments map identically into the common
copy. Indeed both $|\mu|$ and $k(\mu)$ add over blocks, and
every refinement preserves total charge. This gives the asserted
maps over the moment algebra. The degree-zero empty block retains
$\Mom$ as an abstract base.
\end{proof}

\paragraph{The target independent of rank}
One can take the product of $\TT_\pi$ over all choices of the
$s$ sizes. There is also a smaller target using finite formulas.
In that product take the subalgebra generated by the block
Cartans and their jets, and by each single-block edge with its
test multiplied by any monomial in the other block Cartans at
the edge argument. The exponents in these monomials are nonnegative
even in the localized version. Only Cartans at fixed probes are
inverted, since an inverse at a moving edge would introduce the
zero divisors of $r$ as additional poles. Use the indicated inverses or common moments
when present. With one block this is precisely the original
algebra by joint faithfulness. With two it contains the ordinary
tensor product of the two moment-free algebras by independence
of the two families of rows. Under a split each spectator factor
becomes a product of two Cartans, and the active edge splits
by~\eqref{rep:co-formula}. Thus the smaller targets are closed
under refinement. They give a coassociative map on finite words
without choosing an arbitrary family of operators in each rank.
The pole in the two-row example explains the enlargement beyond
the algebraic tensor product.

\par\endgroup

%% file: sections/oval-4-dual-elliptic-cm.tex
\section[Dual elliptic Calogero-Moser]{Floquet opers and dual elliptic Calogero-Moser}
\label{sec:oval4}

\subsection{Elliptic action variables and the elliptic Gaudin model}
The dual of elliptic Calogero-Moser already occurs in the two-body
construction of Braden, Marshakov, Mironov and Morozov in 1999
\cite{DualCMBMMM}. Choosing the dual position so that its square is
proportional to the energy of the elliptic model leads to a Hamiltonian elliptic in
the conjugate momentum. Marshakov's description by generating
functions related the dual Hamiltonians to coefficients of theta
functions on the Jacobian of the original spectral curve \cite{Mar}.
This gives a reason to look for the dual commuting functions among
coefficients of a determinant section. Theorem~\ref{thm:zotov-oval4} below
gives the commuting functions for the explicit KS current.

The quantum spin problem at this oval comes from elliptic Gaudin
Hamiltonians. Sklyanin and Takebe derived their Bethe Ansatz from the
inhomogeneous eight-vertex model \cite{SklyaninTakebeXYZGaudin}.
The elliptic Knizhnik-Zamolodchikov-Bernard equations
put these operators into a connection over the moduli of pointed tori.
Felder and Varchenko used the critical-level asymptotics of integral
solutions to obtain eigenfunctions \cite{FVKZBCurve}, and developed the
Bethe Ansatz for elliptic dynamical transfer matrices \cite{FVB}. Felder and
Schorr compared separation of variables in the differential and
difference problems on elliptic curves \cite{HistFS}. For the
quantized particle system we take the additive-position limit
of the elliptic-momentum current of \cite{KS,DualCMGZ}.

\par\smallskip\noindent\textbf{Summary of the results.}
Oval~4 relates the dynamical elliptic Gaudin model to the classical
dual elliptic Calogero-Moser system. In rank two the small-step limit
of the dynamical XYZ Bethe equations at oval~2 gives the Gaudin
equations. The Felder-Varchenko parameter varies the flat coefficient
line of the Bethe vector. For two fundamental sites the single Bethe
equation is exactly the magnetic particle level
(Proposition~\ref{prop:oval-four-rank-two-level}).
In arbitrary rank the nested residue equations reconstruct the
ordered Floquet oper from normalized minors on the simple,
nonresonant split chart (Proposition~\ref{prop:mon-diff-completion}).
In degree one the zeros of its top Wronskian fix the dual Calogero-Moser
Hamiltonians. The adjacent minors give conjugate momenta and hence an
oper proof of classical Liouville integrability
(Theorem~\ref{thm:zotov-oval4} and
Proposition~\ref{prop:oval4-wronskian-integrability}). The site kernels
recover the unit-coupling electric connection. We show that the
diagonal entries differ from the Wronskian momenta by the gradient
of a theta product, so the electric coordinates have the same
symplectic form. The two period characters
on each horizontal line are the Floquet data of the Gaudin problem.
Relating them to prescribed Hamiltonian levels of ordinary elliptic
Calogero-Moser at oval~6 remains open.

For the quantized dual particles, the additive-position limit of
the elliptic Pieri rule at oval~2 proves commutativity in every rank
to all orders in $\omega$, for arbitrary $g,h$ at generic positions
(Corollary~\ref{cor:dual-cm-ordered}). For $h>0$, $g/h>0$, strictly
ordered real spectral labels of bounded span, and sufficiently small
$|\omega|$, the same limit gives a normalized joint wave. Fixing the
total translation character leaves $N-1$ locally independent energies
(Theorem~\ref{thm:oval-four-joint-wave}). In the spectral labels the
gauged wave satisfies the quadratic elliptic Calogero-Moser heat
equation (Theorem~\ref{thm:mirror-ecm-heat}).
The change of interlacing measure gives a faithful formal action
of the graded Cherednik algebra. Its normalized theta modes on
symmetric polynomials are exactly the dual particle Hamiltonians
(Theorem~\ref{rep:46-action}). We compute the mixed relations
and prove that the $N$ energies, with the total shift inverted,
generate their own centralizer among invariant rational difference
operators with finite shift support at each elliptic order
(Theorem~\ref{thm:dual-cm-daha-centralizer}). The degree filtration
explains why the independent energies require scaled partitions.
In the other polarization the corrected coordinates act through
the interlacing wave as the ordinary elliptic Calogero-Moser
integrals (Theorem~\ref{rep:46-transfer}). Among the elementary symmetric functions of $c$ only $\sum_i c_i$ still belongs to this image as a multiplication operator at generic coupling
(Corollary~\ref{rep:46-wall}).

Before symmetrization each Grekov-Zotov mode of index $n$ is
a Cherednik translation with parameters $nh,ng$. The two modes
of indices $1,-1$ together with the ordered algebra generate the
extended affine nil-Hecke action
(Theorems~\ref{rep:46-gz-identification} and~\ref{rep:46-nil}).
Section~\ref{rep:46-global} describes the changes of elliptic lift.
At a collision the ordered transform acts on jets of finite order
at each coefficient of $\omega$ (Theorem~\ref{rep:46-jet-integral}).
Section~\ref{sec:cm-ordered-periods} continues the kernel through
both position periods, retaining the shifts of its spectral labels
on the dressed average.

\subsection{A differential oper with prescribed cycle characters}
\label{sec:dual4global}\label{sec:diamond-differential}
Write $\mathcal{E}=\mathbb C/(\mathbb Z+\tau\mathbb Z)$ and denote an odd theta
function by $\vartheta$. The differential $du$ trivializes
$K_{\mathcal E}$. We first describe the oper intrinsically, and then
choose a splitting in which its two period characters can be read off.

\begin{definition}\label{def:oval-four-oper}
A rank-$N$ differential oper with prescribed effective site divisors
$\mathcal B_1,\ldots,\mathcal B_{N-1}$ on $\mathcal E$ consists of a holomorphic bundle
$V$, a holomorphic connection $\nabla$, and a complete flag of subbundles
$0=V_0\subset V_1\subset\cdots\subset V_N=V$. We require
$\nabla V_k\subset V_{k+1}\otimes K_{\mathcal E}$ and require the induced
morphism of lines
\[
 \beta_k:V_k/V_{k-1}\longrightarrow (V_{k+1}/V_k)\otimes K_{\mathcal E}
\]
to be nonzero with zero divisor $\mathcal B_k$. The Leibniz rule makes this
morphism $\mathcal O_{\mathcal E}$-linear. A Miura structure is a second
complete flag preserved by $\nabla$. Isomorphisms preserve the connection
and the flags. For an $\mathrm{SL}(N)$-oper we also fix a horizontal
trivialization of $\det V$.
\end{definition}

\begin{definition}\label{def:oval-four-floquet}
A split Floquet twist identifies $(V,\nabla)$ with an ordered sum
$\bigoplus_{a=0}^{N-1}(L_a,d+c_a\,du)$ of degree-zero lines with flat
connections. Write $A_a,B_a$ for the two constant multipliers
of $L_a$ in a chosen frame upstairs. The sums of the last $k$ summands
give the horizontal Miura flag. The prescribed twist includes the
identifications around both periods.
\end{definition}

In horizontal coordinates $f_a=e^{c_a u}s_a$ the
constant parts of the two multipliers are $e^{c_a}A_a$ and
$e^{\tau c_a}B_a$. Fix $d\ge1$. We take the degree-$d$ theta line $M$
with multipliers $1,e^{-2\pi i d u}$, absorbing other constant factors
of a prescribed characteristic into the $L_a$.

The cyclic line is specified by a map $M^{-1}\to V$ with components
$s_a\in H^0(\mathcal E,M\otimes L_a)$. We work on the chart where
these components have no common zero and the top jet determinant is
generically nonzero. For a local generator $s$ of the image, take
$V_k$ to be the saturation of
$\langle s,\nabla_{\partial_u}s,\ldots,\nabla_{\partial_u}^{\,k-1}s\rangle$.
On the full-rank locus differentiation of the last jet gives the next
one, as required in Definition~\ref{def:oval-four-oper}.
Changing the frame of $M$ adds lower jets to the higher ones and
rescales the leading terms, so the flag descends to $\mathcal E$.
In the theta frame the cyclic components satisfy
\[
 s_a(u+1)=A_a s_a(u),\qquad
 s_a(u+\tau)=B_a e^{-2\pi i d u}s_a(u).
\]
Thus $s_k/s_l$ is a meromorphic section of the flat line
$L_k\otimes L_l^{-1}$ with multipliers $(A_k/A_l,B_k/B_l)$.
Projecting the first $r$ jets to the first $r$ summands gives the
principal minors
\[
 D_r=e^{-u\sum_{a<r}c_a}\operatorname{Wr}(f_0,\ldots,f_{r-1})
     =\det_{0\le j,a<r}\big[(\partial_u+c_a)^js_a(u)\big].
\]
\begin{proposition}\label{prop:oval-four-jet-divisor}
The minor $D_r$ is a section of $M^r\otimes\bigotimes_{a<r}L_a$.
A simple zero of $D_N$ at which the first $N-1$ jets are independent
is a simple site of $\beta_{N-1}$. A zero of a proper $D_r$ away from
$\operatorname{div}(D_N)$ is a failure of transversality with the
Miura flag.
\end{proposition}
\begin{proof}
Under a period the product rule expands each transformed jet in
lower jets, with the same theta multiplier on the diagonal. Taking the
determinant gives the $r$th power of that multiplier and one flat
multiplier from each column. Near a point where the first $N-1$ jets
are independent, complete them to a local frame. In this frame the
top determinant is a unit times the last coefficient of the $N$th jet,
which represents $\beta_{N-1}$. Where $D_N$ is nonzero the jets form
a frame and $D_r$ is the determinant of the projection of $V_r$ to
the first $r$ summands. Its kernel is the intersection with the
horizontal $(N-r)$-plane.
\end{proof}
In particular $D_r$ has degree $rd$. The free zeros of the projected
minors supply the Bethe variables. Fix $D_0=1$. The monic scalar equation of this cyclic flag
is the product, with the largest index on the left,
\[
 \prod_{j=N-1,\ldots,0}
 \left(\partial_u-c_j-\partial_u\log(D_{j+1}/D_j)\right)f=0 .
\]
Indeed each successive factor kills the next column after the previous
factors have acted, by the ordinary Wronskian quotient formula.
The poles of its separate factors at a proper $D_r=0$ are apparent
for the product in the generic simple-root chart.

\subsection{A global inverse for the nested differential equations}
In the same raw-minor convention as in oval~2 the equations are
\begin{equation}
 c_r-c_{r-1}
 +\frac{D'_{r+1}(v)}{D_{r+1}(v)}
 +\frac{D'_{r-1}(v)}{D_{r-1}(v)}
 -\frac{D''_r(v)}{D'_r(v)}=0,\qquad D_r(v)=0,\quad 1\le r<N .
 \label{eq:mon-diff-bethe}
\end{equation}
If $D_r=C\exp(\beta_ru)\prod_j\vartheta(u-v_{rj})$, its last quotient
at $v_{ri}$ is $2\beta_r+
2\sum_{j\ne i}\vartheta'(v_{ri}-v_{rj})/\vartheta(v_{ri}-v_{rj})$.
This gives the familiar double coefficient for roots of the same color.
The constants $\beta_r$ must be retained when changing period lifts.

\begin{proposition}
\label{prop:mon-diff-completion}
Prescribe the nonzero sections $D_r$ with these characteristics. Suppose
the proper roots are simple and neighboring sections have no common
zeros there. For every $k>l$ assume the pair of multipliers
\[
 \left(e^{c_k-c_l} A_k/A_l,\;
 e^{\tau(c_k-c_l)} B_k/B_l\right)
\]
is different from $(1,1)$. Then \eqref{eq:mon-diff-bethe} holds if and
only if the $D_r$ are the stripped Wronskians of an ordered tuple with
the prescribed $c_a$ and characteristics. Fixing the sections, including
their constants, fixes the tuple uniquely.
\end{proposition}
\begin{proof}
For the new column $k$ write $H_r$ for the stripped minor with columns
$0,\ldots,r-2,k$. Differential condensation gives the triangular system
\begin{equation}
 \label{eq:dual-ecm-wronskian-qq}
 D_rH'_r-D'_r H_r+(c_k-c_{r-1})D_r H_r
           =H_{r+1}D_{r-1},\qquad H_{k+1}=D_{k+1}.
\end{equation}
When $k=r$, the two minors $D_r,H_r$ differ only in their last column.
These adjacent identities give the differential $qq$-system of oval~4.
As in the difference case it suffices to solve downwards for $H_1$.
Set $\delta=c_k-c_{r-1}$, $g=H_r/D_r$ and
$R=H_{r+1}D_{r-1}/D_r^2$. The equation becomes
$(e^{\delta u}g)'=e^{\delta u}R$. At a root $v$ of $D_r$ a local
meromorphic primitive exists precisely when the residue of the right
hand side vanishes. For a double pole the condition is
\[
 (H_{r+1}D_{r-1})'(v)
 +\left(\delta-\frac{D''_r(v)}{D'_r(v)}\right)
       (H_{r+1}D_{r-1})(v)=0 .
\]
At $r=k$ this is \eqref{eq:mon-diff-bethe}. For $r<k$ evaluate the
step already solved at $r+1$ at $v$. Its right hand side has
a factor $D_r(v)=0$, whence
\[
 H'_{r+1}(v)=
 \left(\frac{D'_{r+1}(v)}{D_{r+1}(v)}-c_k+c_r\right)H_{r+1}(v).
\]
Substitution reduces the required residue to the original level-$r$
equation; this holds even if $H_{r+1}(v)=0$.

After cancellation of all residues, a primitive $P$ on $\mathbb C$ is
meromorphic and has at worst simple poles above the roots. Its period
laws have the form $P(u+\lambda)=\chi_\lambda P(u)+b_\lambda$,
$\lambda=1,\tau$, where $\chi$ is the displayed character for
$l=r-1$. Commuting the two periods gives
$(\chi_1-1)b_\tau=(\chi_\tau-1)b_1$. At least one multiplier differs
from one. A unique additive constant therefore removes both $b$'s.
Now $g=e^{-\delta u}P$ has its required multipliers and $H_r=gD_r$
is holomorphic. Recover $s_k=H_1$. Differential condensation ascending
from this column reproduces every prescribed $H_r$, including $D_{k+1}$.
Starting with $s_0=D_1$ finishes the induction. Necessity follows from the
same residue equation applied to the actual minors.
\end{proof}

The obstruction concerns the horizontal character. A holomorphically
trivial line may carry nontrivial monodromy, in which case the same
constant adjustment applies. If $(\chi_1,\chi_\tau)=(1,1)$, both
ordinary periods of $e^{\delta u}R\,du$ must vanish after the residue
test. This is sufficient, and the primitive is then unique up to a constant.
The proposition is global on its nonresonant chart for each $d\ge1$.
If prescribed site divisors $B_j$ are distributed among the graded maps
of an oper, the relation between successive quotients is
$G_{j+1}=G_j(B_j)$ for the ascending cyclic flag, since
$G_j\to G_{j+1}\otimes K_{\mathcal{E}}$ has zeros $B_j$. Equivalently, the
Wronskian has common site factors. Removing those at each stage in
this convention gives free zero counts
$M_j=jd-\sum_{a<j}(j-a)\deg B_a$, since the $j$-jet determinant
has vanishing multiplicity $j-a$ at a simple zero of graded map $a$.
Thus $2M_j-M_{j-1}-M_{j+1}=\deg B_j$ if $M_0=M_N=0$ and the
determinant has only the prescribed site zeros. This recovers zero
weight for the free divisors. The all-column reconstruction above
applies directly to the end-source configuration with $Nd$ simple
sites; collision and general weighted strata need separate analysis.

\subsection{The magnetic determinant and the electric connection}
Set $d=1$, $s_a=\vartheta(u-t_a)$, and let the $c_a$ be distinct.
For interpolation at $c_a$ put $w_a=\prod_{b\ne a}(c_a-c_b)$,
$W=\operatorname{diag}(w_a)$, and define
\[
 J_{aa}=\sum_{b\ne a}\frac1{c_a-c_b},\qquad
 J_{ab}=\frac1{c_b-c_a}\ (a\ne b),\qquad
 \mathbb L_4(u)=\sum_{m=0}^{N-1}\frac{J^m}{m!}
                  \operatorname{diag}_a\vartheta^{(m)}(u-t_a).
\]
\begin{proposition}\label{prop:oval-four-magnetic-determinant}
On the degree-one chart with distinct $c_a$, the Wronskian of the
Floquet components gives the classical determinant section
\[
  D_N(u)=\Delta(c)\det\mathbb L_4(u),\qquad
  \Delta(c)=\prod_{a<b}(c_b-c_a).
\]
Thus prescribing its zero divisor fixes the magnetic characteristic
section up to a single constant when its line and characteristic
are fixed.
\end{proposition}
\begin{proof}
Let $V_{ja}=c_a^j$, let $\ell_a$ be the cardinal polynomials at
the nodes $c_a$, and put $D_{ab}=\ell'_b(c_a)$. Differentiation on
polynomials of degree $<N$ gives $D^N=0$ and $J=WD^{\mathsf T}W^{-1}$.
In row $b$, column $a$, the Taylor expansion of
$\ell_b(c_a+\partial_u)\vartheta(u-t_a)$ gives
\[
 \mathbb L_4
 =WV^{-1}\left[(c_a+\partial_u)^j\vartheta(u-t_a)\right]_{ja}W^{-1},
 \qquad \det V=\Delta(c).
\]
Taking determinants proves the identity. The quotient of two sections
of the same line with the same zeros is a nowhere vanishing function
on the compact elliptic curve and hence constant.
\end{proof}

We now compare this Wronskian directly with the rational-coordinate
KS current. Use canonical particle coordinates
$\{P_a,Q_b\}=\delta_{ab}$, fix $C\ne0$, and let $\vartheta$ be the odd
theta function with momentum modulus $\widetilde\tau$ in the upper
half-plane. For $\eta\in\mathbb C$ write
\[
 D_{\rm rat}(u_Z)=
 \det_{\substack{0\le k<N\\1\le a\le N}}
 \left[(Q_a-\eta\partial_{u_Z})^k
                  \vartheta(u_Z+P_a/C)\right],\qquad
 \mathcal H_{\rm rat}(u_Z)=\frac{D_{\rm rat}(u_Z)}{D_{\rm rat}(0)} .
\]
To specify the Fourier normalization let $\lambda=e^{2\pi i u}$ and write
$e^{\pi iNu}\mathcal H_{\rm rat}(u)=\sum_{r\in\mathbb Z}A_r(-\lambda)^r$.
The following theorem is due to Zotov
\cite[Theorem~1, \S7.1 and (C.4)]{ZotovKS2026}.

\begin{theorem}\label{thm:zotov-oval4}
For every $N\ge1$ and fixed $\widetilde\tau,C,\eta$ as above, the
functions $\mathcal H_{\rm rat}(u)$ and $\mathcal H_{\rm rat}(v)$
Poisson-commute for all fixed spectral arguments on the chart
$D_{\rm rat}(0)\ne0$. One can choose $N$ arguments so that the
resulting $N$ commuting Hamiltonians are functionally independent on
a dense open subset of the full $2N$-dimensional phase space.
On the chart $A_0\ne0$, the $N$ ratios $A_r/A_0$, $1\le r\le N$,
also give a complete family of commuting Hamiltonians.
\end{theorem}

For $\eta\ne0$ take $u_Z=-v$, $P_a/C=t_a$ and $Q_a=\eta c_a$.
Oddness identifies the $k$th row at $u_Z=-v$ with
$-\eta^k(c_a+\partial_v)^k\vartheta(v-t_a)$ in column $a$. Thus
\[
 D_{\rm rat}(-v)=(-1)^N\eta^{N(N-1)/2}D_N(v),\qquad
 \mathcal H_{\rm rat}(-v)=D_N(v)/D_N(0).
\]
The row factors are nonzero constants, so at a simple zero the two
matrices have the same right null line. The canonical particle bracket
in these oper variables is $\{t_a,c_b\}=\delta_{ab}/(C\eta)$.

\subsubsection{Liouville integrability from the jet Wronskians}
The following argument recovers Theorem~\ref{thm:zotov-oval4} from the
nested differential $qq$-relations. Number the colors from $1$ to $N$
in this argument. Let $Z_k$ be the zero divisor of the principal
$k$-column Wronskian $D_k$ and put $Z_0=\varnothing$. Work first where
each divisor is simple and successive divisors are disjoint. Choose
local orderings and lifts with $\sum_{z\in Z_k}z=\sum_{a=1}^k t_a$.
In the odd theta frame the quotient
$D_k(v)/\prod_{z\in Z_k}\vartheta(v-z)$ is then constant in $v$.

\begin{proposition}\label{prop:oval4-wronskian-integrability}
For $z_i\in Z_k$, put $\rho=\vartheta'/\vartheta$ and define
\begin{equation}
 \pi_i^{(k)}=c_k-\sum_{y\in Z_{k-1}}\rho(z_i-y)
                      +2\sum_{\substack{l=1\\l\ne i}}^{k}\rho(z_i-z_l).
 \label{eq:oval4-wronskian-momenta}
\end{equation}
At $k=N$ these functions and the zeros give local coordinates in which
\[
 \sum_{i=1}^N d\pi_i^{(N)}\wedge dz_i
       =\sum_{a=1}^N dc_a\wedge dt_a .
\]
Consequently the map to the unordered top divisor has Lagrangian fibers
on its regular locus. The center is included in this identity.
\end{proposition}
\begin{proof}
Let $z_i\in Z_k$ and $y_j\in Z_{k-1}$. At $y_j$ equation
\eqref{eq:mon-diff-bethe}, with the colors indexed from one, gives
\[
 c_k-c_{k-1}
  +\frac{D_k'}{D_k}(y_j)+\frac{D'_{k-2}}{D_{k-2}}(y_j)
       =\frac{D''_{k-1}}{D'_{k-1}}(y_j).
\]
The last quotient is $2\sum_{l\ne j}\rho(y_j-y_l)$ since
$\vartheta$ is odd. Substituting the factorizations of $D_k$ and
$D_{k-2}$ into this adjacent-minor identity gives a second expression
for the preceding momentum,
\[
 \pi_j^{(k-1)}=c_k-\sum_{i=1}^k\rho(z_i-y_j).
\]
Set $\lambda_k=\sum_i\pi_i^{(k)}\,dz_i$. By the Abel sum,
$d\sum_i z_i-d\sum_j y_j=dt_k$. Subtracting the two expressions for
successive ranks and using $\rho(-v)=-\rho(v)$ gives
\[
 \lambda_k-\lambda_{k-1}-c_k\,dt_k
 =-d\log\prod_{i,j}\vartheta(z_i-y_j)
       +2\,d\log\prod_{i<l}\vartheta(z_i-z_l).
\]
All differentials here vary the particle data at fixed modulus.
At rank one $z_1=t_1$ and $\pi_1^{(1)}=c_1$. Taking an exterior
derivative and summing in $k$ proves the two-form identity. Its
right-hand side has rank $2N$, so the $N$ pairs on the left are
independent. In these coordinates fixing all $z_i$ leaves a
Lagrangian fiber.

To obtain a common chart for these divisors and the connection below,
take distinct $t_a$ modulo periods and $c_a=R\gamma_a$ with the
$\gamma_a$ pairwise distinct. Divide row $j$ of the stripped jet
matrix by $R^j$, starting at $j=0$. With
$v(y)=(1,y,\ldots,y^{k-1})^{\mathsf T}$ its column $a$ becomes
\[
 v(\gamma_a)\vartheta(x-t_a)+
 R^{-1}v'(\gamma_a)\vartheta'(x-t_a)+O(R^{-2}).
\]
The leading determinant is $\det[v(\gamma_a)]_{a\le k}
\prod_{a\le k}\vartheta(x-t_a)$. At the simple zero near $t_i$ only
the correction in column $i$ contributes to first order. Differentiating
the Vandermonde in $\gamma_i$ gives
\[
 z_i^{(k)}=t_i-\frac1R
 \sum_{\substack{j\le k\\j\ne i}}\frac{1}{\gamma_i-\gamma_j}
       +O(R^{-2}).
\]
For $i<k$ the difference from $z_i^{(k-1)}$ is nonzero to first order.
Thus all divisors are simple and consecutive ones disjoint for large $R$.
\end{proof}

Write $\mathcal R(v)=D_N(v)/D_N(0)$ on the chart $D_N(0)\ne0$.
In the odd theta frame the product formula gives
\[
 \mathcal H_{\rm rat}(-v)=\mathcal R(v)
      =\prod_{i=1}^N\frac{\vartheta(v-z_i)}{\vartheta(-z_i)}.
\]
Proposition~\ref{prop:oval4-wronskian-integrability} shows that the
$z_i$ Poisson commute for the particle bracket, which differs from
the one in the displayed two-form by a nonzero constant.
All fixed evaluations of $\mathcal R$ therefore commute.
To see their independence, choose a reference configuration $m_0$ on
this chart and fix the spectral arguments $v_i=z_i(m_0)$. At $m_0$
the variation with respect to the particles satisfies
\[
 d\mathcal R(v_i)=-\frac{D'_N(v_i)}{D_N(0)}\,dz_i .
\]
The nonzero diagonal factors exhibit $N$ independent evaluations.
Meromorphicity extends involution wherever the ratios are defined,
and the rank is $N$ on a dense open set for every $\eta\ne0$.

Finally the theta period law gives
$A_{r+N}=\omega^r M A_r$, where $\omega=e^{2\pi i\widetilde\tau}$
and $M=\exp(2\pi i\sum_a t_a)=A_N/A_0$.
The normalized Fourier coefficients depend only on the top divisor,
so their ratios commute. The recurrence and
$\mathcal H_{\rm rat}(0)=1$ express every fixed evaluation in terms
of $A_1/A_0,\ldots,A_N/A_0$ on their common chart. The independent
evaluations above thus imply independence of all $N$ ratios. This
also identifies the last ratio with Zotov's total momentum character
\cite[(C.3)--(C.4), (C.11)]{ZotovKS2026}.
Locally its logarithm generates common translation of the $c_a$ up
to a constant. Fixing the lifted Abel sum and reducing by this
translation leaves $N-1$ independent Hamiltonians.

At $\eta=0$ the determinant factors into a Vandermonde in the $Q_a$
times $\prod_a\vartheta(u_Z+P_a/C)$. Its normalized ratio depends
only on the momenta, and its simple zeros $-P_a/C$ are independent.
The fixed-evaluation and Fourier arguments apply to this free family.

\subsubsection{The electric connection at the sites}
Returning to the oper determinant $D_N$, its zeros $z_i$, with
$\sum_i z_i=\sum_a t_a$ in compatible lifts, specify the magnetic level. They also give
the electric particle positions. At a simple zero choose
$b_i\in W^{-1}\ker\mathbb L_4(z_i)$ nonzero and set
\[
 \Psi_{ia}(u)=b_{ia}e^{c_a u}
       \frac{\vartheta(z_i+u-t_a)}{\vartheta(u)},\qquad
 K(u)=\Psi'(u)\Psi(u)^{-1}.
\]
In the preceding scaling the stripped matrix at $z_i=z_i^{(N)}$
tends after row rescaling to the Vandermonde times a diagonal matrix
with precisely its $i$th entry zero. The matrix identity in
Proposition~\ref{prop:oval-four-magnetic-determinant} identifies
$b_i$ with its right null vector before taking the limit. Normalize
$b_i$ to tend to the $i$th coordinate vector. For fixed $u$ away from
the period lattice, dividing each column $a$ of $\Psi$ by $e^{c_a u}$
now gives a matrix tending to the identity. Thus the invertibility
condition below holds on the same nonempty open set.

On the split chart where the $z_i$ are distinct and $\det\Psi$ is
nonzero at one regular point, this yields the unit-coupling connection
\[
 K_{ii}=p_i,\qquad
 K_{ij}=\frac{\vartheta'(0)\vartheta(u+z_i-z_j)}
 {\vartheta(u)\vartheta(z_i-z_j)}\quad(i\ne j)
\]
after a constant diagonal gauge. Indeed the column sum of $\Psi$
vanishes to order $N-1$ by the kernel jet constraints, and each
other column has at worst a simple pole at zero. Thus
$e^{-u\sum c_a}\det\Psi$ is holomorphic there and doubly periodic by
the Abel equality. Since it is nonzero, the local factorization of
$\Psi$ after that column operation has powers
$-1,\ldots,-1,N-1$ times a holomorphic invertible left factor.
The residue of $K$ plus the identity has rank one and diagonal entries
one: the latter follows because each diagonal of $K$ is elliptic
with at most a single simple pole. The constant diagonal gauge
normalizes every off-diagonal residue to one. The period laws then
give the displayed Kronecker section by uniqueness in its nontrivial
degree-zero relative line. The two right period matrices of the
fundamental solution have eigenvalues $e^{c_a}$ and
$e^{\tau c_a+2\pi i t_a}$, with left $B$ transition
$\operatorname{diag}(e^{-2\pi i z_i})$. Hence the electric problem
here prescribes simultaneous monodromy characters of a connection.
Identifying these two characters with prescribed characteristic
coefficients of the eCM Higgs matrix requires a separate spectral
comparison. The symplectic comparison can be made directly.

\begin{shufflelemma}[Electric momenta on the split chart]
In the odd theta frame, for any number of sites,
\[
 p_i=\pi_i^{(N)}-\sum_{j\ne i}\rho(z_i-z_j),\qquad
 \sum_i dp_i\wedge dz_i=\sum_a dc_a\wedge dt_a .
\]
\end{shufflelemma}
\begin{proof}
Write $C=\sum_a c_a$, $f_a(x)=e^{c_ax}\vartheta(x-t_a)$, and
$W_k=\operatorname{Wr}(f_1,\ldots,f_k)=e^{x\sum_{a\le k}c_a}D_k(x)$.
In the diagonal gauge above set
\[
 F_i(x)=\sum_a b_{ia}e^{-c_a z_i}f_a(x),\qquad
 S_i(u)=\sum_a\Psi_{ia}(u)=F_i(z_i+u)/\vartheta(u).
\]
The jets of $F_i$ of orders $0,\ldots,N-1$ vanish at $z_i$.
Since $D_{N-1}(z_i)\ne0$, its last coefficient is nonzero. Replacing
$f_N$ by $F_i$ therefore multiplies $W_N$ by a nonzero constant.
The derivative at $z_i$ of the new determinant is
$W_{N-1}(z_i)F_i^{(N)}(z_i)\ne0$. In the second derivative the
last two row orders are $(N-1,N)$ and $(N-2,N+1)$, respectively.
Expanding in the last column gives
\[
 \frac{F_i^{(N+1)}}{F_i^{(N)}}(z_i)
 =\frac{W_N''}{W_N'}(z_i)-\frac{W_{N-1}'}{W_{N-1}}(z_i)
 = C+\pi_i^{(N)} .
\]
The last equality follows from the product formulas, oddness of
$\vartheta$ and equation~\eqref{eq:oval4-wronskian-momenta}.

The leading vector of $S'=KS$ lies in the $(N-1)$-eigenspace of
the residue, spanned by the vector with every entry one. A common
rescaling gives $S_i=u^{N-1}(1+s_i u+O(u^2))$. Comparing the Taylor
expansion of $F_i/\vartheta$ in the shifted coordinate and the next
order of the system gives, respectively,
\[
 (N+1)s_i=C+\pi_i^{(N)},\qquad
 Ns_i=p_i+\sum_{j\ne i}\bigl(s_j+\rho(z_i-z_j)\bigr).
\]
Summing the second equality gives $\sum_i s_i=\operatorname{tr}K=C$
by the determinant of $\Psi$. Eliminating $s_i$ proves the first
claim. The difference of the canonical one-forms is
$-d\log\prod_{i<j}\vartheta(z_i-z_j)$, so the second claim follows
from Proposition~\ref{prop:oval4-wronskian-integrability}.
\end{proof}

For $N=2$, $c_0=c$, $c_1=-c$, a normalized top section
$D_2=C\vartheta(u-z_1)\vartheta(u-z_2)$ and
$D_1=C'\vartheta(u-t)$ give
\[
 2c=\frac{\vartheta'(t-z_1)}{\vartheta(t-z_1)}
    +\frac{\vartheta'(t-z_2)}{\vartheta(t-z_2)} .
\]
The odd theta has $\vartheta''(0)=0$. The electric determinant is
$(y-p_1)(y-p_2)-\Phi(z_1-z_2,u)\Phi(z_2-z_1,u)$, with $\Phi$
the displayed Kronecker kernel. The product is $\wp(u)-\wp(z_1-z_2)$
by its poles and zeros. This exhibits both the spectral parameter of
the electric matrix and the distinct role of the lifted character $c$
in the Bethe equation.

\subsection{The two-site Wronskian and the monodromy level at oval~4}
Take two fundamental sites $z_1,z_2$, put $Z=(z_1+z_2)/2$,
$z=z_1-z_2$, and write $\bar t=2Z-t$, $s=t-Z$, $Q=2c$.
The two cleared evaluations on the A-regular chart are
$f_+(u)=e^{cu}\theta(u-t)$ and $f_-(u)=e^{-cu}\theta(u-\bar t)$.
The equation $\operatorname{Wr}(f_+,f_-)=C\theta(u-z_1)\theta(u-z_2)$
reduces, by evaluation at a site, to
\[
 Q=\zeta_A(t-z_1)+\zeta_A(t-z_2),\qquad
 p=\tfrac12[\zeta_A(t-z_1)-\zeta_A(t-z_2)]+\zeta_A(z).
\]
For distinct sites, $e^{2c}\ne1$ and regular roots, the first
equation describes the Bloch lines of the two-site dynamical Gaudin
problem with the specified A-multiplier. The logarithmic lifts matter
for this band spectrum.

\begin{proposition}\label{prop:oval-four-rank-two-level}
Suppose the sites and roots are separated, the displayed theta
denominators are nonzero, and $\wp(s)\ne\wp(z/2)$.
Where $Q-2\zeta_A(s)\ne0$, the two-site Bethe equation is the
equation of the magnetic Hamiltonian level
\[
 \wp(z/2)=H_D(Q,s)=\wp(s)-\frac{\wp'(s)}{Q-2\zeta_A(s)}.
\]
On its graph the electric and magnetic two-forms satisfy
$dp\wedge dz=dQ\wedge ds$.
\end{proposition}
\begin{proof}
Set $a=z/2$. The elliptic addition law gives
\[
 \zeta_A(s-a)+\zeta_A(s+a)-2\zeta_A(s)
     =\frac{\wp'(s)}{\wp(s)-\wp(a)}.
\]
Indeed the linear difference between $\zeta_A$ and the Weierstrass
zeta cancels from the left side. The Bethe equation identifies the
sum of its first two terms with $Q$, giving the asserted level.
For the two-form take a local branch of
$F=\log[\theta(s-a)\theta(s+a)/\theta(z)]$.
Its $s$ derivative is $Q$ and its $z$ derivative at fixed $s$ is
$-p$. Applying $d$ to $dF=Q\,ds-p\,dz$ proves the identity.
\end{proof}

The classical two-particle dual illustrates the meaning of elliptic momentum.
In the Jacobi normalization of Braden-Marshakov-Mironov-Morozov,
let $Q$ be the dual position, $P$ its conjugate momentum, $k$ the modulus
and $g_{\rm cl}$ the classical coupling. The dual Hamiltonian satisfies
\begin{equation}
 \left(\frac{\partial H}{\partial P}\right)^2
 =\left(1-\frac{2g_{\rm cl}^2}{Q^2}-H^2\right)
  \left(1-k^2+k^2H^2\right).
 \label{eq:dual4-classical-quartic}
\end{equation}
The coefficients of this quartic are rational in $Q$. At fixed generic $Q$
its solution is elliptic in $P$, with an effective modulus that varies with
$Q$ when the interaction is present. The free branch is
$H=\operatorname{cn}(P\mid k)$ at $g_{\rm cl}=0$
\cite[\S3, (16)--(19)]{DualCMBMMM}.

The level fixes the site separation on
the magnetic side. On the electric side the corresponding invariant
is the A-monodromy of the unit-coupling connection $\partial_u-L(u)$.
The independent calculation of $H$ at oval~6 shows why replacing
this monodromy by the energy needs an additional argument.

For $N$ fundamental sites with simple Wronskian zeros,
Proposition~\ref{prop:oval-four-magnetic-determinant} gives the
cleared determinant for $f_a(u)=e^{c_au}\theta(u-t_a)$. Expanding
its theta columns in Fourier series gives the classical
KS generating function at the dual-eCM specialization,
up to the scalar and spectral exponential of the theta frame. This
fixes the momentum modulus to $\tau$. On the regular chart the site
functions commute. A kernel at each simple zero supplies a horizontal
matrix whose logarithmic derivative reconstructs the unit-coupling
Krichever connection. The two Darboux forms satisfy
$\sum_i dp_i\wedge dz_i=\sum_a dc_a\wedge dt_a$.

The resulting many-site quantum statement concerns the fundamental
joint first-order Gaudin equations on the generically split Floquet
chart. At fixed sites and momenta the $N!$ joint lines are labeled by
bijections between colors and cycle characters
\cite[Theorem~7.2, pp.~17--19]{StandaloneECM}. Fixing A-multipliers alone allows additional logarithmic sheets.
Identification with a specified full higher-rank Bethe algebra still
requires a generating-operator theorem. Coalescing $N$ sites yields
the $m=1$ one-point Fourier oper when the limiting Wronskian is
nonzero and proportional to $\theta^N$, the first $N-1$ jets stay
independent, and their common null vector has no zero components.
Quadratic KZB fusion at higher $m$ on the symmetric channel gives the
scalar coupling $m(m+1)$, while control of all fused site operators
remains open. In rank two the two-site equation has infinitely many
A-cycle Fourier shifts at finite modulus, since its cleared leading
coefficient is a product of two theta functions. The trigonometric
limit gives the one-root XXX equation below. The finite-modulus bispectral oper,
its global $QQ$ system and its quantum chain are outstanding parts of
the reflected presentation.
\subsection{The fundamental dynamical Gaudin eigenproblem}
\label{amsframe:gaudin-floquet}

There is a quantum problem whose spectral parameters are precisely the
cycle characters of the electric connection at this oval. Take $N$
fundamental sites at distinct $z_i\in \mathcal{E}_\tau$, with one occurrence
of each color in $(\mathbb C^N)^{\otimes N}$. This is the weight
$(1,\ldots,1)$ sector for $\mathrm{GL}(N)$ and the zero-weight sector for
$\mathrm{SL}(N)$. Its coefficient space has dimension $N!$. Wavefunctions
are meromorphic in the dynamical coordinates
$\lambda_1,\ldots,\lambda_N$. Label a component by the permutation
$\pi$ sending a color $a$ to the site $\pi(a)$ carrying that color.
We fix the sign by taking the derivative part of the site operator to
be $\sum_a E_{aa}^{(i)}\partial_{\lambda_a}$ and subtracting the
Kronecker exchange term. The $\mathrm{GL}(N)$ diagonal interaction at distinct
sites vanishes in this sector. In this convention the simultaneous
equations $\mathcal G_i\Psi=p_i\Psi$ are
\begin{equation}
 \partial_{\lambda_a}\Psi_\pi
  =p_{\pi(a)}\Psi_\pi+
   \sum_{b\ne a}\Phi(z_{\pi(a)}-z_{\pi(b)},\lambda_a-\lambda_b)
                 \Psi_{\pi\circ(ab)},\qquad 1\le a\le N .
 \label{amsframe:gaudin-perm}
\end{equation}
Indeed the matrix units at the two sites exchange their colors, and
the derivative at site $\pi(a)$ differentiates the $a$th dynamical
coordinate. On removing the scalar Cartan term, the convention
$\sigma_w(z)=\Phi(z,-w)$ of \cite{FVKZBCurve} is related by reversing
the dynamical coordinates and conjugating the components by
$\operatorname{sgn}(\pi)$. We use \eqref{amsframe:gaudin-perm}
throughout this comparison.

A shift of $\lambda_a$ by $1$ acts in the trivial period frame.
A shift by $\tau$ uses the diagonal bundle transition with entries
$e^{-2\pi i z_{\pi(a)}}$. The Floquet multipliers are the residual
scalars after these transitions have been removed. The flatness of
\eqref{amsframe:gaudin-perm} can be seen in the three-color sector:
in the commutator of two covariant derivatives, disjoint exchanges
commute and the two orders of overlapping exchanges cancel by the
three-term Fay identity for $\Phi$. Near $\lambda_a=\lambda_b$, with
their average fixed, the residue of the normal equation is the
transposition matrix $S_{ab}$. Its exponents are $-1,+1$. Equivariance
under exchanging the two colors makes the constant Taylor coefficient
anticommute with $S_{ab}$ and the linear coefficient commute with it.
In the solution starting at exponent $-1$ the first correction has
eigenvalue $+1$. The forcing at the resonant second correction therefore
has eigenvalue $-1$, so the logarithmic obstruction vanishes. The
local monodromy of each diagonal meridian is trivial. The resulting
cycle operators commute \cite[Theorem~7.2, pp.~17--19]{StandaloneECM}.

At fixed distinct sites and fixed momenta on a nonempty generic analytic
chart, the joint Floquet lines are indexed by the bijections from the
colors to the $N$ pairs of cycle characters of $\partial_u-K(u)$
\cite[Theorem~7.2, pp.~17--19]{StandaloneECM}. We recall the two steps in this
identification. For $m$ a large positive integer take
$p_j=2\pi\mathrm i(m+1/N)j$ and choose dynamical coordinates with
distinct imaginary parts modulo $\operatorname{Im}\tau$. Along each
A-cycle the exchanges are smooth. After removal of the diagonal
exponential, an exchange between sites $i,j$ has a factor
$e^{(p_i-p_j)v}$ in the path parameter $0\le v\le1$.
Integration by parts bounds the primitive of the exchange matrix by
$O(m^{-1})$ uniformly along the path. Its entries are uniformly
bounded, so the fundamental matrix in this frame and its derivative
are bounded as well. Integrating by parts once more in the integral
equation gives
\[
 M_{A,a}=\operatorname{diag}_{\pi}\bigl(e^{p_{\pi(a)}}\bigr)+O(m^{-1})
\]
for the A-cycle of color $a$. The $N$ phases stay distinct. A generic
linear combination of these commuting matrices separates the $N!$
permuted tuples. Color permutations act freely on a tuple with
distinct entries, so its orbit accounts for all joint lines.
Simplicity and the free orbit persist on the generic split chart.
The same estimate gives $N$ distinct A-characters for $\partial_u-K$
on this chart.

Fix a color $a$. Permuting the other colors acts transitively on the
lines with a given A-character in coordinate $a$ and preserves their
B-character in that coordinate. Hence the B-cycle matrix for $a$ is a
polynomial in $M_{A,a}$, by interpolation at its $N$ distinct values.
Moving the other coordinates conjugates both cycle matrices.
Coalesce them at zero and keep the path of $u=\lambda_a$ away from
zero. The coefficients in the $a$th equation converge along this path,
so the polynomial relation persists. On components invariant under
permutations of the other colors, the index is just $i=\pi(a)$ and the
restricted equation is $\partial_uY=K(u)Y$, with diagonal entries
$p_i$, exchanges $\Phi(z_i-z_j,u)$ and the same period transitions.
Its $N$ distinct A-characters exhaust the possible values for $a$,
and the polynomial gives the corresponding B-characters. This proves
the asserted labeling. Fixing sites and A-multipliers thus imposes
$\operatorname{Spec} M_A(\partial_u-K)=\{e^{c_a}\}$ on this chart.
Fixing these multipliers can admit several momenta and logarithmic
lifts. Identifying the scalar oper
with a universal generating differential operator of a full dynamical
Bethe algebra would require a coefficientwise comparison in one
representation and theta gauge \cite{TV}.

For example let $N=2$, $z=z_1-z_2$, $\lambda=\lambda_1-\lambda_2$ and
$p_1=-p_2=p$. Put $Z=(z_1+z_2)/2$. The two-component solution at a
regular root $t$ is
\[
 \Psi_t(\lambda)=e^{c\lambda}
 \begin{pmatrix}\Phi(z_1-t,\lambda)\\-\Phi(z_2-t,\lambda)\end{pmatrix}.
\]
Substitution in the two rows gives
$p=c+\zeta_A(z)-\zeta_A(t-z_2)$ and
$p=-c+\zeta_A(z)+\zeta_A(t-z_1)$. Their difference recovers the
one-root Bethe equation. Its A-multiplier is $e^c$. In the centered
B-frame $\operatorname{diag}(e^{-\pi i z},e^{\pi i z})$, its
B-multiplier is $e^{\tau c+2\pi i(t-Z)}$.
The root $2Z-t$ has the same $p$ and the reciprocal A-multiplier.
Finally, coalescence of the two fundamental sites in the symmetric
channel selects the zero-weight line $\mathbb C X_1X_2$ in
$\operatorname{Sym}^2\mathbb C^2$. Both
$E_{12}E_{21}$ and $E_{21}E_{12}$ act on this line by $2$.
The regularized quadratic KZB Hamiltonian consequently gives the
one-point relative Lam\'e operator $-\partial_u^2+2\wp(u)$ up to a
scalar function of $\tau$ in the Schr\"odinger normalization.
The antisymmetric channel is the trivial spin representation and the
root interaction vanishes there \cite{FVKZBCurve,StandaloneECM}.

In the trigonometric limit the product of the two site sines has
only three Fourier modes. Replacing $\zeta_A(x)$ by $\pi\cot(\pi x)$
in the two formulas for $p$ and multiplying $c-p$ by $c+p$ gives
$c^2=p^2-\pi^2/\sin^2(\pi z)$. Hence $u=-p-\pi\cot(\pi z)$ satisfies
\[
 u^2+2\pi\cot(\pi z)u-(c^2+\pi^2)=0,\qquad
 \frac{(u-c-\pi i)(u+c-\pi i)}{(u-c+\pi i)(u+c+\pi i)}
 =e^{2\pi iz}.
\]
Away from the poles this is the one-root XXX Bethe equation for
sites $\pm c$ and step $-2\pi i$.

\subsection{The XYZ to Gaudin limit and the electric connection}
\label{sec:oval-four-xyz-limit}
The small-step limit $2\to4$ can be taken in the scalar root
equations and in the electric transfer matrix. The root equations
fix the sign of the Gaudin twist. The matrix limit identifies the
electric momenta and tests what spectral information is retained
by the A-cycle exponent.

\subsubsection{The two twists and lifting Gaudin roots}
Fix local lifts of the ordered roots and the site centers $\xi_m$,
away from the diagonals and the site divisors. In the additive theta
frame set $\zeta=e^{\gamma c_{\rm FV}}$. The zero-weight XYZ root
equations of Section~\ref{sec:oval2} read
\[
 B_i(t,\gamma)=
 \prod_{j\ne i}\frac{\theta(t_j-t_i-\gamma)}{\theta(t_j-t_i+\gamma)}
 \prod_m\frac{\theta(t_i-\xi_m-(k_m+1)\gamma/2)}
              {\theta(t_i-\xi_m+(k_m-1)\gamma/2)}
 =e^{2\gamma c_{\rm FV}}.
\]
Since $B_i(t,0)=1$, choose the logarithm vanishing at zero.
The functions $F_i(t,c,\gamma)=\gamma^{-1}\log B_i(t,\gamma)-2c$
extend holomorphically to $\gamma=0$. Differentiating the two
theta quotients gives
\[
 F_i(t,c,0)=2\sum_{j\ne i}\zeta_A(t_i-t_j)
            -\sum_m k_m\zeta_A(t_i-\xi_m)-2c .
\]
Thus $F_i=0$ is the elliptic Gaudin equation with twist
$c_{\rm G}=-c_{\rm FV}$ in the convention of
Proposition~\ref{prop:oval-four-rank-two-level}. For one root and
two fundamental sites the sum of the two site terms is $2c_{\rm G}$.
For site weight $2m$ at the origin, passing from $\theta$ to $\sigma$
gives the one-point Hermite exponent
$b=c_{\rm G}+2\zeta(1/2)\sum_a s_a$.

At a solution $(t^0,c^0,0)$ in the FV convention, write
$J=\partial_t F(t^0,c^0,0)$ and $e=(1,\ldots,1)^{\mathsf T}$. Its entries are
\[
 J_{ij}=-2\zeta_A'(t_i^0-t_j^0)\quad(i\ne j),\qquad
 J_{ii}=2\sum_{j\ne i}\zeta_A'(t_i^0-t_j^0)
                 -\sum_m k_m\zeta_A'(t_i^0-\xi_m).
\]
\begin{proposition}\label{prop:oval-four-lifted-roots}
At fixed $c=c^0$, a Gaudin solution with $\det J\ne0$ lifts uniquely
near $t^0$ to a holomorphic family of ordered scalar XYZ roots for
small $\gamma$. If the Abel lift $\sum_i t_i=S(\gamma)$ is prescribed
and $c$ varies, $(t,c)$ has a unique local holomorphic lift provided that
\[
             \det\begin{pmatrix}J&-2e\\ e^{\mathsf T}&0\end{pmatrix}\ne0,
\]
where $S$ is holomorphic and $S(0)=\sum_i t_i^0$.
\end{proposition}
\begin{proof}
The two matrices are the Jacobians of $F=0$ with fixed $c$ and of
$(F,\sum_i t_i-S)=0$, respectively. Apply the holomorphic implicit
function theorem and exponentiate on the chosen logarithmic sheet.
\end{proof}
For one root the bordered determinant is $2$ even when $J=0$.
In that case the Abel lift fixes $t=S(\gamma)$ and
$c=(2\gamma)^{-1}\log B_1(S(\gamma),\gamma)$, while the
fixed-twist root can ramify. These statements concern lifted scalar
roots. Reconstructing a Miura oper also requires a compatible theta
characteristic and a non-torsion step. A transfer eigenstate requires
the corresponding Bloch boundary conditions.

\subsubsection{The electric two-form}
Take $x_a=e^{hc_a}$ at fixed lifted $c_a$. On a chart where the simple
site roots and kernels extend holomorphically after divided differences
and the limiting fundamental matrix is invertible at a regular $u$,
the kernel-frame transfer is
$\vartheta(u)B_h(u)/\vartheta(u+h)=I+hK(u)+O(h^2)$.
Put $p_i=K_{ii}$. In the diagonal entries of
\eqref{eq:mon-dual2-electric}, the theta factor
$\vartheta(w+h)/\vartheta(w)$, $w=u-(N-1)h$, cancels the external
theta quotient to first order. The position factors contribute
$-h\sum_{j\ne i}\zeta_A(z_i-z_j)$, giving
\[
 \pi_i^{(N)}=\lim_{h\to0}h^{-1}\log Y_i
       =p_i+\sum_{j\ne i}\zeta_A(z_i-z_j).
\]
Here the logarithm vanishes at $h=0$, and the first equality follows
from the adjacent-minor formula of Section~\ref{sec:dual2-exact-symplectic}.
The expansions also hold for first derivatives off the discriminants.
Divide \eqref{eq:dual2-exact-symplectic} by $h$ and take the limit.
The difference of the momentum one-forms is
$d\log\prod_{i<j}\vartheta(z_i-z_j)$, so
$\sum_i dz_i\wedge dp_i=\sum_a dt_a\wedge dc_a$.

\subsubsection{The electric energy at fixed A-cycle exponent}
\label{sec:rank-two-mirror-trace-differential}
Set $k=hc$ in Section~\ref{sec:rank-two-mirror-trace} and
$\rho=\vartheta'/\vartheta$. At a regular simple solution of
$2c=\rho(s_0+T)-\rho(s_0-T)$, dividing
\eqref{eq:mon-rank2-k} by $h$ gives an even holomorphic equation
with $s=s_0+O(h^2)$. For sites $s_0,-s_0$ and source point $T$
the electric momentum is
\[
 P=\lim_{h\to0} l/h-\rho(2s_0)
   =\rho(2s_0)-\tfrac12[\rho(s_0+T)+\rho(s_0-T)] .
\]
The two terms in the trace \eqref{eq:rank-two-mirror-trace} are exchanged
under $h\mapsto-h$. Their logarithms are
$\pm hP+\tfrac12h^2\rho'(2s_0)+O(h^3)$, hence
\begin{equation}\label{eq:rank-two-mirror-trace-differential}
 H=2+h^2\bigl(P^2+\rho'(2s_0)\bigr)+O(h^4).
\end{equation}
Since $\rho'(v)=-\wp(v)-2\zeta(1/2)$, the coefficient is the
unit-coupling electric energy $P^2-\wp(2s_0)$ up to a constant.

To vary this energy at fixed $c$, take the branch $s_0=T+b$ at
regular $T$ and large $|c|$, where $b=-1/(2c)+O(c^{-2})$.
Writing $A=\rho(s_0+T)$, $B=\rho(s_0-T)$ and $C=\rho(2s_0)$ gives
$P^2-c^2=(C-A)(C-B)$. Expanding in $b$ yields
\[
 P^2+\rho'(2s_0)-c^2
    =b\bigl(\rho\rho'+\tfrac12\rho''\bigr)(2T)+O(b^2)
    =-\frac{1}{4c}\left(\frac{\vartheta''}{\vartheta}\right)'(2T)
          +O(c^{-2}).
\]
At finite elliptic modulus the displayed derivative is nonconstant
by theta quasiperiodicity. Thus the lifted A-cycle exponent alone
does not specify the electric level. The second cycle characters
vary along this family, and identifying the electric level from the
marked period data remains open.

\subsection{The nodal limit to oval 7 and the elliptic momentum face}
\label{sec:dualface}
The arrows on this face change either the displacement of the flag or
the modulus of its theta sections. To compare the paths one must keep
the twist to first order when the displacement vanishes. Work with
\[
 z=e^{2\pi i u},\quad p_a=e^{2\pi i t_a},\quad
 q=e^{2\pi i\epsilon},\quad x_a=e^{\epsilon c_a},\quad
 F_\omega(v)=\theta_\omega(e^{-2\pi i v}),\quad
 F_0(v)=1-e^{-2\pi i v}.
\]
The additive theta section $e^{\pi i v}F_\omega(v)$ equals
$i\omega^{-1/8}\vartheta(v)$ with the odd first Jacobi theta
normalization. At $\omega=0$ this section equals $2i\sin(\pi v)$.
Column constants, a common row factor depending on $u$, and factors
depending on the row number convert between the two frames exactly.

\subsubsection{Difference to differential at fixed modulus}
For a holomorphic section $s_a$ in the additive frame set
$f_a=e^{c_a u}s_a(u)$. The row of order $b$ of the translated cyclic
matrix is $e^{-c_a u} f_a(u+b\epsilon)$ in column $a$. Subtracting
lower rows replaces the first $j$ evaluations by forward differences
of orders $0,\ldots,j-1$ without changing the determinant. Hence
\begin{equation}
 \epsilon^{-j(j-1)/2} D_j^{(\epsilon)}(u)
   \longrightarrow
 e^{-u\sum_{a<j}c_a}\operatorname{Wr}(f_0,\ldots,f_{j-1})(u).
 \label{eq:mon-dual-confluence}
\end{equation}
Each divided row extends holomorphically at $\epsilon=0$, with entries
$(\partial_u+c_a)^b s_a$. The same statement holds for every column
subset and all its $u$ derivatives on compact subsets of the cover.
For distinct $c_a$ the Vandermonde
$\Delta(x)/\epsilon^{N(N-1)/2}$ tends to $\Delta(c)$. When $N=2$
the first nonconstant row gives $f_0 f'_1-f'_0 f_1$ after removal
of the two character exponentials.

The equations follow at the same time. At a simple root $v_\epsilon$
of the normalized $D_r^{(\epsilon)}$, the ratio of its evaluations at
$v_\epsilon-\epsilon$ and $v_\epsilon+\epsilon$ is
\[
 -1+\epsilon\,
 \frac{(D_r^{(\epsilon)})''(v_\epsilon)}
      {(D_r^{(\epsilon)})'(v_\epsilon)}+O(\epsilon^2).
\]
The neighbor ratios in \eqref{eq:mon-dual-bethe} have logarithmic
increments $\epsilon D'_{r\pm1}/D_{r\pm1}$ to first order.
Adding the twist increment $\epsilon(c_r-c_{r-1})$ gives exactly
\eqref{eq:mon-diff-bethe}. The implicit function theorem supplies
$v_\epsilon$ near each simple limiting root. This calculation holds
also if all normalized sections depend holomorphically on $\epsilon$.
A common exponential in each column shifts the logarithmic derivative
of $D_j$ by $j$ times a constant; these contributions cancel between
the three colors. This is the flag and Bethe arrow $2\to4$.

\subsubsection{Nodal sections, the finite matrices and a commuting square}
At fixed nonzero displacement the nodal limit replaces $F_\omega(u-t_a)$
by $1-p_a/z$. Multiplication of the $b$th row by $q^b z$ gives
$(q^bz-p_a)x_a^b$, the linear sections and the cyclic polynomials of
oval~5. In particular the principal minor of size $j$ changes by
$q^{j(j-1)/2}z^j$. This explicit factor fixes how the twists enter if
one writes the Bethe equations in monic polynomial conventions.
The matrix has limit $I-z^{-1}SP$, where $S$ and $P$ are as in
oval~2. Nodal characteristic sites are its eigenvalues. These claims
hold with bounded nonzero positions in the multiplicative chart.
They compare simple divisors away from its missing two endpoints.

Here is a matrix comparison through the remaining corner for all $N$.
Change the interpolation nodes to
$y_a=(e^{\epsilon c_a}-1)/\epsilon$. Affine reparametrization leaves
the values of Lagrange polynomials unchanged. With $t=q^{-1}$,
\[
 (S^n)_{ba}=
 \ell_b^{(y)}\left(t^n y_a+(t^n-1)/\epsilon\right)
 \ \longrightarrow\ 
 \ell_b^{(c)}(c_a-2\pi i n)
 =\big(e^{-2\pi i nD^{\mathsf T}}\big)_{ba},
\]
where $D_{ab}=\ell'_b(c_a)$. This limit includes negative integers
$n$. The interpolation polynomials have fixed degree $N-1$ and
coefficients uniformly bounded for separated $c_a$ and small $\epsilon$.
Their evaluations in this display grow at most polynomially in $|n|$
times $e^{C|n|}$ on compact parameter sets, since
$(e^{-2\pi i n\epsilon}-1)/\epsilon=O(|n|e^{C|n|})$.
The theta weights decay quadratically exponentially in $n$ at a
fixed modulus bound $|\omega|<\rho<1$. Thus the full matrix limit
may be taken termwise. Set $A=D^{\mathsf T}$. In the multiplicative
theta frame it is
\begin{equation}
 \mathcal L_0(u)=\sum_{m=0}^{N-1}\frac{A^m}{m!}
                \operatorname{diag}_a F_\omega^{(m)}(u-t_a).
 \label{eq:mon-dual-frame-current}
\end{equation}
Indeed the $n$th Fourier mode has derivative $-2\pi i n$ and $A^N=0$.
With $\kappa=\omega^{1/8}/i$, $D_t=\operatorname{diag}(t_a)$ and
$W=\operatorname{diag}(w_a)$ as in oval~4, changing to the odd theta
gives the full relation
\[
 \mathcal L_0(u)=\kappa^{-1}e^{-\pi i u}e^{-\pi iA}
       W^{-1}\mathbb L_4(u)W e^{\pi iD_t}.
\]
Thus the diagonal and left factors are explicit even away from zeros
of the determinant. At the node \eqref{eq:mon-dual-frame-current}
becomes
\[
 I-z^{-1}e^{-2\pi iA}P,\qquad P=e^{2\pi iD_t}.
\]
Conjugating by $W$ gives the rational RS matrix
$e^{-2\pi iJ}P$, at coupling $2\pi i$ in these units. Alternatively
one obtains precisely this matrix by the confluence of $SP$ in the
nodal polynomial problem $5\to7$.

For a direct check in the odd-theta frame, the leading matrix at
$4\to7$ is
\[
 \kappa^{-1}\mathbb L_4(u)
 = e^{-\pi i u}e^{\pi iJ}
   \left(e^{2\pi i u}I-e^{-2\pi iJ}P\right)e^{-\pi iD_t}
     +O(\omega).
\]
The error here is additive locally uniformly, including at a site.
In rank two $A^2=0$ so the translated interpolation matrix is
$I-2\pi i A$; its two invariant coefficients are immediate from
the trace and determinant, with determinant $p_0p_1$.
The same division of differences in
\eqref{eq:mon-dual-confluence}, applied to $F_\omega$, gives a
holomorphic two-parameter family of every normalized principal and
mixed minor through $(\epsilon,\omega)=(0,0)$. Hence on the
noncolliding chart the two routes agree for minors, Bethe roots and
their equations, and in the displayed interpolation frame for the
matrix current itself. This compares the classical characteristic
levels and the scalar nested systems. It leaves open limits of
physical state spaces as roots collide or go to the node.

\subsection{Quantum particle Hamiltonians and their joint eigenfunctions}
\label{sec:quantum-4}
The canonical confluence in \eqref{eq:mon-dual-frame-current} also
gives a direct quantization of the magnetic characteristic current.
In \eqref{eq:qup-alternant} set
\[
 x_a=e^{\epsilon c_a},\qquad t=e^{\epsilon g},\qquad
 q_{\rm s}=e^{\epsilon h},\qquad
 (U_af)(c)=f(c+h e_a).
\]
Here $e_a$ is the $a$th coordinate vector. In these logarithmic
coordinates the shift $T_a$ becomes $U_a$ exactly. The shift $h$ and
coupling $g$ are independent. On distinct $c_a$ the two Vandermondes in a summand
vanish to the same order, $N(N-1)/2$. Their leading terms give
\begin{equation}
 \mathcal C_{\omega,g,h}(z)=
 \sum_{n\in\mathbb Z^N}(-z)^{|n|}
 \omega^{d(n)}
 \frac{\Delta(c+gn)}{\Delta(c)}
 \prod_a U_a^{n_a}
 =\sum_{r\in\mathbb Z}(-z)^r C_r .
 \label{eq:qup-dualcm}
\end{equation}
This is a coefficientwise limit in $\omega$, so it involves no exchange
of an analytic limit with an infinite sum. The $c_a$ enter rationally.
The theta series in translations keeps the elliptic momentum
dependence. Taking $g=-2\pi i$ and replacing $U_a$ by $e^{2\pi i t_a}$
gives the shifts $c_a-2\pi i n_a$ in the classical interpolation
calculation. The ratios of the resulting scalar modes are the classical
Fourier Hamiltonians of Theorem~\ref{thm:zotov-oval4}.
The particle eigenvalue problem is $C_r\Psi=E_rC_0\Psi$ at fixed
total translation character, with $C_0=1+O(\omega)$.
The fundamental Gaudin equations earlier in the chapter instead act on
spin components and specify monodromy of the associated connection.

\input{sections/quantum-dual-confluence}

\input{sections/oval-four-joint-wave}
\input{sections/mirror-ecm-heat}

\subsubsection{The free coupling and the one-row wave}
\begin{proposition}\label{prop:oval-four-free-shifts}
Fix $g=h$ and let $k_1,\ldots,k_N$ be distinct. On the open set of
distinct coordinates $c_a$, the following symmetric function
diagonalizes the full current coefficientwise in $\omega$.
\begin{align*}
 \Psi_{k}(c)
 &=\frac{\det_{a,b}[e^{k_bc_a}]}{\Delta(c)},&
 \mathcal C_{\omega,h,h}(z)\Psi_{k}
 &=\left(\prod_b\Theta_\omega(ze^{hk_b})\right)\Psi_{k}.
\end{align*}
\end{proposition}
\begin{proof}
Writing $M_\Delta$ for multiplication by $\Delta(c)$ gives
\[
 \mathcal C_{\omega,h,h}(z)
 =M_\Delta^{-1}
    \left(\prod_a\Theta_\omega(zU_a)\right)M_\Delta .
\]
Each summand of the conjugated current gives the translated
Vandermonde in \eqref{eq:qup-dualcm}. Every exponential in the
alternant has the same multiset of translation eigenvalues
$\{e^{hk_b}\}_{b=1}^N$, giving the stated scalar.
\end{proof}
At $k=1$ this is the Schur alternant limit of the interlacing wave,
with $k_i=-a_i$ and the determinant quotient normalized at $c=0$.

For the specialization $A=(K,0,\ldots,0)$, let $M_k$ be the
Dirichlet moment functional, continued coefficientwise from $k>0$,
\[
 M_k(v^\alpha)=\frac{\prod_{i=1}^N(k)_{\alpha_i}}{(Nk)_{|\alpha|}} .
\]
It satisfies the simplex relation $\sum_i v_i=1$, since
$\sum_i(k+\alpha_i)=Nk+|\alpha|$. Set $B(s)=e^{-hs/2}b(s)$ and
$W_K(v)=\prod_i B(Kv_i)^{k-1}$. Since $B(0)=1$, the powers in $W_K$
are defined as formal series in $K$.

\begin{proposition}\label{prop:dual-cm-moment-wave}
For $h\ne0$, $k=g/h$ and $Nk\notin\{0,-1,-2,\ldots\}$, put
\[
 \Phi_K(c)=
 \frac{M_k\!\left(e^{-K\sum_i c_i v_i}W_K(v)\right)}{M_k(W_K(v))},
 \qquad d_K(z)=\Theta_\omega(ze^{-hK})\Theta_\omega(z)^{N-1}.
\]
The wave satisfies $\Phi_K(0)=1$ and
$\prod_i U_i\Phi_K=e^{-hK}\Phi_K$. Each coefficient of $K^j$ has
degree at most $j$ in $c$, and the pencil identity
\[
 \bigl([z^0]d_K(z)\bigr)\,\mathcal C_{\omega,g,h}(w)\Phi_K
      =d_K(w)C_0\Phi_K
\]
holds coefficientwise in $K$ and $\omega$.
\end{proposition}
\begin{proof}
First take $h,k>0$ and $K>0$ with bounded span. The Dirichlet
description \eqref{eq:oval-four-dirichlet-root} is continuous as the
top labels coalesce. For a row $(u,0,\ldots,0)$ of length $r$, the
only possibly nonzero child entry is $v=u(1-V_1)$. Thus the fraction
removed is $V_1\sim\operatorname{Beta}(k,(r-1)k)$. Iteration gives
a Dirichlet vector of parameter $(k,\ldots,k)$ for the successive
increments divided by $K$. The additional factor at each link reduces
to $[b(u-v)b(v)/b(u)]^{k-1}$. Their product telescopes to
$\bigl[\prod_i b(Kv_i)/b(K)\bigr]^{k-1}$. Normalization at $c=0$
cancels the scalar denominator. Replacing $b(s)$ by $B(s)$ in the
numerator factors changes their product by a scalar because $\sum_i v_i=1$.
Dominated convergence in the Dirichlet variables now gives the displayed
wave and the specialization of \eqref{eq:oval-four-branch-pencil}.

At each bidegree in $K,\omega$, the moments have denominators
$(Nk)_m$ only. The normalizing series has constant term one in $K$,
so its formal inverse introduces no other poles in $k$. The identity
extends by rationality from $k>0$ to every indicated $k$ and by
polynomial dependence on $h$ to complex $h\ne0$. The degree bound
and the central character follow from the exponential and the
simplex relation.
\end{proof}
The one-row condition can be weaker than the conditions of
Corollary~\ref{cor:oval-four-formal-gaps}. For instance, $N=3$ and
$k=-1/2$ give $Nk=-3/2$ but $2k=-1$.
The ancillary material gives an independent derivation from the one-row
polynomials and the three-particle Fourier determinant.

\paragraph{The rational Ruijsenaars boundary}
Putting $\omega=0$ restricts the current to subset shifts and makes
$C_0=1$. For $1\le r\le N$,
\[
 C_r\big|_{\omega=0}
 =\sum_{|I|=r}
    \prod_{a\in I,\,b\notin I}
       \frac{c_a-c_b+g}{c_a-c_b}\prod_{a\in I}U_a .
\]
These are the rational Ruijsenaars operators of Section~\ref{sec:oval7}.
At $g=h$ the same conjugation diagonalizes this entire boundary family,
with eigenvalues $e_r(e^{hk_1},\ldots,e^{hk_N})$.

\subsection{The dual rational elliptic DAHA and its formal particle action}
\label{rep:4}
We construct a formal particle realization of the
\emph{dual $\mathrm{rat.el.DAHA}$} at oval~4. Here duality exchanges particle positions and spectral
variables between ovals 6 and 4. The name refers to the rational elliptic
DAHA of \cite[\S3.6]{IntroReview} in the opposite polarization.
On the ordinary elliptic side Etingof's Cherednik sheaf satisfies the
Poincar\'e-Birkhoff-Witt theorem \cite[Thm.~2.17]{DualCMEtingof}.
At the critical twist the global sections of its spherical subalgebra
form the polynomial algebra generated by the quantum elliptic
Calogero-Moser integrals. There are $N-1$ independent generators in
relative type $A_{N-1}$ \cite[Thm.~6.1]{DualCMEFMV}.

One can take the limit $2\to4$ before restricting to symmetric
functions. We first fix the parameters in the factorization of
Grekov and Zotov \cite[(1.3), (1.4), (1.7), (1.17)]{DualCMGZ}.
Their shift is $q^{-x_i\partial_{x_i}}$. Their Vandermonde uses
$t^{n_j}x_i-t^{n_i}x_j$. For $i'=N+1-i$ take
\[
 x_i=e^{\epsilon c_{i'}},\qquad q_{\rm GZ}=e^{-\epsilon h},
 \qquad t_{\rm GZ}=e^{-\epsilon g}.
\]
The two inversions implement our signs in~\eqref{eq:qup-dualcm}.
The reversal places the cyclic translation at the same end as
in~\eqref{low:demazure}. Write $s_{ab}$ for the plain transposition
and $\partial_{ab}=(1-s_{ab})/(c_a-c_b)$ for the divided difference,
with the denominator on the left. For $a=i'$, $b=j'$ one obtains
\begin{equation}\label{eq:dual4-rational-reflection}
 R_{ij}(t_{\rm GZ}^n)
 =1+\frac{(t_{\rm GZ}^n-1)x_j}{x_i-x_j}(s_{ab}-1)
 \ \longrightarrow\ 1+ng\partial_{ab}.
\end{equation}
In particular $\partial_{ab}^2=0$ and the inverse has $-n$ in
place of $n$. We first construct the ordered action giving the
normalized Hamiltonians. We then compare its generators with the
individual factors in Section~\ref{rep:46-gz}.

\input{sections/rep-4}

\input{sections/rep-46-gz}
\input{sections/rep-46-blocks}

%% file: sections/quantum-dual-confluence.tex
\paragraph{The additive limit of the normalized commutator}
Put $H_r=C_0^{-1}C_r$ in this section. Shifting every $n_a$ by one
preserves the additive Vandermonde ratio and gives
$C_{r+N}=\omega^r(\prod_aU_a)C_r$. The simultaneous shift is
central. Thus in rank two the normalized modes commute at every
coupling and to every order, with just one relative Hamiltonian.

\begin{corollary}\label{cor:dual-cm-ordered}
At generic positions and arbitrary $g,h$, the full difference
operators at oval~4 obey
\[
 [H_r,H_s]=0\qquad (N\geq1).
\]
\end{corollary}
\begin{proof}
Use $x_i=e^{\epsilon c_i}$, $t=e^{\epsilon g}$,
$Q=e^{\epsilon h}$. After any preceding shifts $a$, the next
coefficient is regular at $\epsilon=0$ as a meromorphic function
of the $c_i$. Its value there is
\[
 \frac{\Delta(c+ha+gn)}{\Delta(c+ha)} .
\]
The shifts are exactly $U^n$ for every $\epsilon$. At each fixed
order in $\omega$ there are finitely many words in
$D_rD_0^{-1}D_s$ because $D_0=1+O(\omega)$. Its specialization
is therefore $C_rC_0^{-1}C_s$, in the same operator order.
Thus specialization preserves products, zero-mode inverses and
commutators. Theorem~\ref{thm:dual-all-rank-pieri} gives the multiplicative
operator identity in every rank. At each order it is a rational
identity in $Q,t,x_i$, so it specializes along the stated path for
arbitrary $g,h$ at generic $c_i$. At $h=0$ the shifts are the identity
and commutativity also follows directly.
\end{proof}

%% file: sections/oval-four-joint-wave.tex
\subsubsection{Joint particle waves from interlacing spectral parameters}
\label{sec:oval-four-joint-wave}
Let $h>0$, $k=g/h>0$, and let $A=(a_1,\ldots,a_r)$ be a strictly
decreasing real row. Write $|A|=\sum_i a_i$. A row $B=(b_1,\ldots,b_{r-1})$
interlaces $A$, written $B\prec A$, if $a_i\ge b_i\ge a_{i+1}$.
We use the absolute Vandermonde in the Dixon-Anderson probability kernel
for these decreasing real rows,
\[
 L_k(A,dB)=\frac{\Gamma(rk)}{\Gamma(k)^r}
 \frac{|\Delta(B)|}{|\Delta(A)|^{2k-1}}
 \prod_{i=1}^r\prod_{j=1}^{r-1}|a_i-b_j|^{k-1}
 \,dB,\qquad B\prec A ,
\]
with density zero outside the interlacing region. Successive transitions with fixed top row give the usual measure on
interlacing arrays \cite{OvalFourCorners}. Interlacing integrals also
occur in the trigonometric degeneration to Heckman-Opdam functions
\cite{OvalFourSun}. Here the elliptic branching coefficients of
Theorem~\ref{thm:dual-all-rank-pieri} supply an additional factor
at each transition. Define the even function
\[
 b(s)=\frac{e^{hs/2}\Theta_\omega(e^{-hs})}
 {s\,\left.\frac{d}{du}\Theta_\omega(e^{-hu})\right|_{u=0}},
 \qquad b(0)=1,
\]
and set
\begin{equation}\label{eq:oval-four-branch-tilt}
 R(A,B)=\left(
 \frac{\prod_{i=1}^{r}\prod_{j=1}^{r-1}b(a_i-b_j)}
 {\prod_{i<j}b(a_i-a_j)\prod_{i<j}b(b_i-b_j)}
 \right)^{k-1}.
\end{equation}
Evenness follows by theta inversion. Fix a bound $M>0$ on the span
of the top row before choosing $\omega$. Every difference in an interlacing
array lies in $[-M,M]$. At $\omega=0$ one has
$b(s)=2\sinh(hs/2)/(hs)>0$ there, so for sufficiently small $|\omega|$
the real logarithm continues to a single branch of $\log b(s)$ throughout
this interval. We use this branch in \eqref{eq:oval-four-branch-tilt}.
The span bound matters already for real $0<\omega<1$. The theta
product gives the first positive zero of $b(s)$ at $s=-\log(\omega)/h$.

Set $F_1((a);c)=e^{-ac}$ and, for $r\ge2$, define
\begin{align}
 F_r(A;c_1,\ldots,c_r)
 &=\int_{B\prec A}e^{-c_1(|A|-|B|)}R(A,B)
      F_{r-1}(B;c_2,\ldots,c_r)\,L_k(A,dB),\nonumber\\
 \Phi_A(c)&=\frac{F_N(A;c)}{F_N(A;0)}\qquad (r=N).
 \label{eq:oval-four-interlacing-wave}
\end{align}
Only the final integral is normalized. At $c=0$ the integrand at
$\omega=0$ is positive. As $\omega\to0$, the ratio of each factor
$R$ to its value at zero tends uniformly to one on arrays of span at
most $M$. The same holds for the product over the at most $N-1$
transitions. Integrating against the positive weight at $\omega=0$
therefore gives $F_r(A;0)/\bigl(F_r(A;0)\vert_{\omega=0}\bigr)\to1$ uniformly
for strictly ordered rows of every length $r\le N$ and span at most
$M$. All these normalizers are nonzero on a common disk depending on
$N,h,k,M$.

\begin{theorem}\label{thm:oval-four-joint-wave}
Fix $N$, $h>0$, $k=g/h>0$, and a bound $M$ on the span of the
strictly ordered real row $A$. On a disk in $\omega$ about zero
depending on $N,h,k,M$, the wave $\Phi_A$ is holomorphic in
$\omega$, symmetric and entire in $c$, and satisfies $\Phi_A(0)=1$.
With
\[
 d_A(z)=\prod_{i=1}^N\Theta_\omega(ze^{-ha_i}),\qquad
 d_{A,0}=[z^0]d_A(z)=1+O(\omega),
\]
it satisfies the full particle pencil
\begin{equation}\label{eq:oval-four-branch-pencil}
 d_{A,0}\,\mathcal C_{\omega,g,h}(z)\Phi_A
       = d_A(z)\, C_0\Phi_A,\qquad
 \Bigl(\prod_iU_i\Bigr)\Phi_A=e^{-h|A|}\Phi_A .
\end{equation}
The first identity holds coefficientwise in $\omega$ and as a convergent
identity for small $|\omega|$, $z\in\mathbb C^\times$, at distinct $c_i$.
For the formally left-normalized Hamiltonians $C_0^{-1}C_r$ the
eigenvalues are the coefficients of $(-z)^r$ in $d_A(z)/d_{A,0}$.
At fixed total translation character these eigenvalues have $N-1$
locally independent parameters near each strictly ordered $A$ for
sufficiently small $|\omega|$.
\end{theorem}

\begin{proof}
\emph{The finite branching coefficient.}
First assume $a_N\ge0$ and choose partitions $\lambda$ of length at most
$N$ with $\epsilon\lambda\to A$, $\epsilon\downarrow0$. In the polynomial
branching formula of Proposition~\ref{prop:dual-ers-conditional-branch}
take $Q=e^{-\epsilon h}$, $t=Q^k$, $x_i=e^{-\epsilon c_i}$. For
a parent $\lambda$ of length $r$ and child $\nu$, each quadruple of
factors indexed by $1\le i\le j<r$ uses the same offset
$\alpha=k(j-i)$. The numerator arguments are
$\nu_i-\nu_j,\lambda_i-\lambda_{j+1}$ and the denominator arguments
are $\lambda_i-\nu_j,\nu_i-\lambda_{j+1}$. All are nonnegative. The
factor at argument $d$, and the corresponding Jack factor, are
\[
 f_{\epsilon,\alpha}(d)=\prod_{l=0}^{d-1}
 \frac{\Theta_\omega(e^{-\epsilon h(\alpha+l+1)})}
      {\Theta_\omega(e^{-\epsilon h(\alpha+l+k)})},
 \qquad f_{J,\alpha}(d)=\frac{(\alpha+1)_d}{(\alpha+k)_d}.
\]
Here $(u)_d=\prod_{l=0}^{d-1}(u+l)$, with $(u)_0=1$.
The initial values cancel within each quadruple. The finite formulas
are regular for every fixed $k>0$ on a sufficiently small disk in
$\omega$. After removing the simple zero at the origin in additive
coordinates, the remaining $e^{-hs/2}b(s)$ has no zero on the bounded interval
in use. Indeed $\alpha+l+k>0$ and the bounded values of
$\epsilon(\alpha+l+k)$ stay in that interval. The finite, cross-multiplied
identity at independent $Q,t$ thus specializes to $t=Q^k$ for every
real $k>0$ by regularity.

\emph{Uniform comparison up to the interlacing walls.}
Let $L(s)=\log b(s)-hs/2$. For $0\le\epsilon d\le M$ and the finitely many
offsets above,
\begin{align*}
 \log\frac{f_{\epsilon,\alpha}(d)}{f_{J,\alpha}(d)}
 &=\sum_{l=0}^{d-1}\!
   \bigl[L(\epsilon(\alpha+l+1))-L(\epsilon(\alpha+l+k))\bigr]\\
 &=(1-k)L(\epsilon d)+O(\epsilon).
\end{align*}
Indeed $L(0)=0$ and its first two derivatives are uniformly bounded
on a neighborhood of $[0,M]$ on a smaller closed disk in $\omega$.
Taylor expansion leaves a Riemann sum for $(1-k)L'$ with error
$O(d\epsilon^2+\epsilon)$. In a quadruple the two numerator
arguments have the same sum as the denominator arguments, so replacing
$L(s)$ by $\log b(s)=L(s)+hs/2$ leaves its contribution unchanged.
Collecting all pairs gives exactly $R(\epsilon\lambda,\epsilon\nu)$.
The ratio of the full elliptic array weight to its Jack weight is
therefore the product of these factors times $1+O(\epsilon)$, uniformly
over the array, even when successive rows meet.

\emph{Limit of the underlying probability measures.}
At Jack parameter $1/k$, the branching rule and evaluation at $1^r$
are given in \cite[Ch.~VI, \S10]{MacdonaldBook}. If $C_J(\lambda,\nu)$
denotes the quadruple product with $f_{J,\alpha}$, the transition
probability is $C_J(\lambda,\nu)D_{r-1}(\nu)/D_r(\lambda)$, where
\[
 D_r(\lambda)=P_\lambda^{(1/k)}(1^r)=
 \prod_{i<j}\frac{((j-i+1)k)_{\lambda_i-\lambda_j}}
                    {((j-i)k)_{\lambda_i-\lambda_j}} .
\]
The evaluation factors telescope in a full array. At strictly
interlacing limiting rows, divide the transition mass by
$\epsilon^{r-1}$ and use $\Gamma(x+a)/\Gamma(x+b)\sim x^{a-b}$.
The mixed differences contribute $\prod_{i,j}|a_i-b_j|^{k-1}$.
The same-row factors and the evaluation quotient give
$|\Delta(B)|/|\Delta(A)|^{2k-1}$. In a quadruple with $i<j$ the four
gamma constants cancel. The $r-1$ diagonal quadruples each contribute
$1/\Gamma(k)$, and the evaluation quotient contributes
$\Gamma(rk)/\Gamma(k)$. This gives the displayed kernel $L_k$.

For completeness its normalization follows by taking a Dirichlet vector
$(V_1,\ldots,V_r)$ with parameters $(k,\ldots,k)$. The roots of
\begin{equation}\label{eq:oval-four-dirichlet-root}
 \prod_{j<r}(u-b_j)=\sum_{i=1}^r V_i\prod_{l\ne i}(u-a_l)
\end{equation}
interlace $A$. Evaluation at $a_i$ gives the inverse transformation
$V_i=\prod_j(a_i-b_j)/\prod_{l\ne i}(a_i-a_l)$. Its absolute Jacobian
in $r-1$ simplex coordinates is $|\Delta(B)|/|\Delta(A)|$, by the Cauchy
determinant. Substitution in the Dirichlet density gives $L_k$.

Spread each discrete array mass uniformly over its half-open mesh cube.
Extend the mesh densities and the limiting density by zero to the same
$\mathbb R^{N(N-1)/2}$. The mesh densities converge almost everywhere to the product of
the transition densities. The boundary of the limiting polytope has
Lebesgue measure zero for distinct top entries. Both measures have
mass one, so the densities converge in $L^1$ by Scheff\'e's lemma.
This controls walls even for $0<k<1$. The exponential and all the factors
in \eqref{eq:oval-four-branch-tilt} are continuous bounded tests on
the common compact set of rows, uniformly for $c$ in compact sets
and $\omega$ in a smaller closed disk. Applying the uniform comparison
to numerator and denominator proves
\[
 \frac{P_\lambda(e^{-\epsilon c_1},\ldots,e^{-\epsilon c_N};Q,t,\omega)}
      {P_\lambda(1^N;Q,t,\omega)}
 \longrightarrow\Phi_A(c)
\]
locally uniformly. In this ratio both sums may first be divided by
$D_N(\lambda)$, so the limiting denominator is $F_N(A;0)$, bounded
away from zero on a smaller disk. In particular the limit is symmetric in $c$.
Each difference of consecutive row sums is between $a_N$ and $a_1$.
The integral is therefore entire of exponential type in $c$ and
holomorphic on the indicated disk in $\omega$.

\emph{The spectral pencil.}
The finite eigenvalue product
$\prod_i\Theta_\omega(zt^{N-i}Q^{\lambda_i})$ tends to $d_A(z)$.
The multiplicative shifts translate $c_i$ by $+h$ exactly, and the
multiplicative Vandermonde ratio tends to
$\Delta(c+gn)/\Delta(c)$. At fixed order in $\omega$ there are only
finitely many translations. Local uniformity in $\omega$ gives
coefficientwise convergence of the waves by Cauchy's formula. The
cross-multiplied pencil of Theorem~\ref{thm:dual-all-rank-pieri}
therefore gives \eqref{eq:oval-four-branch-pencil}. The analytic
current converges normally on compact sets away from position
diagonals and $z=0,\infty$, since $\omega^{d(n)}$ has quadratic
decay while the translated wave grows at most exponentially in
$\sum_i|n_i|$ and the translated Vandermonde grows polynomially.
Only the formal assertion uses $C_0^{-1}$, with $C_0=1+O(\omega)$.

Row sums telescope under common translation of the positions. Adding
$u$ to every label multiplies the wave by $e^{-u\sum_i c_i}$ and
replaces $z$ by $ze^{-hu}$ in $d_A$, which allows arbitrary ordered
real top rows. Finally set $s_i=e^{-ha_i}$. At $\omega=0$ the
eigenvalues are the elementary symmetric functions of the $s_i$.
Their Jacobian is a Vandermonde determinant, nonzero at distinct
$s_i$. On fixing $\prod_i s_i$, the first $N-1$ eigenvalues still
have rank $N-1$. This rank persists for sufficiently small $|\omega|$.
\end{proof}

\begin{corollary}\label{cor:oval-four-formal-gaps}
For complex $h\ne0$ and $k=g/h$ with
$rk\notin\{0,-1,-2,\ldots\}$ for $2\le r\le N$, the wave and pencil
extend formally in the spectral gaps at a common label and in
$\omega$. After removal of the common exponential, the coefficients
at each spectral degree are polynomials in the positions, rational
in $k$ coefficientwise in $\omega$.
\end{corollary}
\begin{proof}
Subtract the common label and scale every array entry by one formal
variable. The series $\log b(s)$ is even with zero constant term.
At each spectral degree the exponential and the weights give a
polynomial symmetric separately in each row of the array. To integrate
a symmetric child polynomial, write it in the elementary symmetric
functions of the child. Equation~\eqref{eq:oval-four-dirichlet-root}
expresses them in the parent and the Dirichlet variables, with moments
\[
 \mathbb E\prod_iV_i^{m_i}
    =\frac{\prod_i(k)_{m_i}}{(rk)_{\sum_i m_i}} .
\]
The result is a symmetric parent polynomial. Iteration and division
by the normalization, whose constant spectral term is one, give the
claimed coefficients. At each degree the Taylor coefficients from
$b(s)$ are polynomial in $h$, since its argument enters through $hs$.
The pencil on the positive real chamber thus extends by polynomial
identity in the labels and $h$ and rational identity in $k$ at every
bidegree. A common label shift restores the central exponential.
\end{proof}

Choosing boundary conditions that select the spectral labels, and proving
completeness in the resulting space of functions, remain open.

%% file: sections/mirror-ecm-heat.tex
\subsubsection{The elliptic Calogero-Moser heat equation in the spectral labels}
\label{sec:mirror-ecm-heat}
The interlacing integral gives an equation in the labels in every rank.
Let $h>0$, $k=g/h>0$, $m=k-1$, and use the normalized odd theta factor
$T(x)=x b(x)$ of Section~\ref{sec:oval-four-joint-wave}. In this paragraph write
$L=T'/T$ and $C=T'''(0)/3$, so that $T'(0)=1$. In the additive label
coordinate the periods of the Weierstrass function form the zero lattice of $T$, generated
by $2\pi i/h$ and $-(\log\omega)/h$. Its Laurent expansion and theta
quasiperiodicity give $L'(x)=-\wp(x)+C$.
Hence, in units with kinetic coefficient $-1/2$, the Hamiltonian
\[
 -\tfrac12\sum_{i=1}^r\partial_{a_i}^2
       -k(k-1)\sum_{i<j} L'(a_i-a_j)
\]
is the quadratic operator of \eqref{eq:quantum-ecm-H} on this lattice,
up to the scalar $-\binom r2 k(k-1)C$. Explicitly, take
$z_i=-ha_i/(2\pi i)$, $e^{2\pi i\tau}=\omega$, and $g/\hbar=k$
in \eqref{eq:quantum-ecm-H}. Multiplying that operator by
$(-h/(2\pi i\hbar))^2$ and subtracting $\binom r2 k(k-1)C$ gives the label operator above.

\begin{theorem}\label{thm:mirror-ecm-heat}
Fix $h>0$, $k=g/h>0$ and $M>0$. For $A=(a_1,\ldots,a_N)$ real
with $a_1>\cdots>a_N$ and $a_1-a_N<M$, take $|\omega|$ sufficiently
small in terms of $N,h,k,M$ and use the branch of
\eqref{eq:oval-four-branch-tilt} continued from $\omega=0$. Put
\[
 \Psi_N(A;c)=|\Delta(A)|^k F_N(A;c)
      =|\Delta(A)|^k F_N(A;0)\Phi_A(c).
\]
Then the following identity holds for all $c\in\mathbb C^N$.
\begin{equation}\label{eq:mirror-ecm-heat}
 \left[-\tfrac12\sum_i\partial_{a_i}^2
       -k(k-1)\sum_{i<j}L'(a_i-a_j)
       -(k-1)h^2\omega\partial_\omega\right]\Psi_N
    =-\tfrac12\sum_i c_i^2\,\Psi_N .
\end{equation}
In particular the equation holds coefficientwise in $\omega$.
\end{theorem}

\begin{proof}
Write $H_r$ for the displayed $r$-particle Hamiltonian and
$D=\omega\partial_\omega$. At a link $B\prec A$ of lengths $r-1,r$,
the Vandermondes in the Dixon-Anderson density and the factors in
\eqref{eq:oval-four-branch-tilt} cancel to give the recursion
\[
 \Psi_r(A;c)
 =\frac{\Gamma(rk)}{\Gamma(k)^r}\!
  \int_{B\prec A} e^{-c_1(|A|-|B|)}\mathcal K(A,B)
       \Psi_{r-1}(B;c_2,\ldots,c_r)\,dB ,
\]
where
\[
 \mathcal K(A,B)=
 \left[
 \frac{\prod_{i,j}T(|a_i-b_j|)}
 {\prod_{i<j}T(a_i-a_j)\prod_{i<j}T(b_i-b_j)}
 \right]^m .
\]
Complex powers use the branch continued from $\omega=0$.
The kernel identity for successive ranks is a specialization of
the elliptic source identity \cite{MirrorLangmannKernel}. Related
integral constructions for the nonstationary elliptic Calogero-Sutherland
equation appear in \cite{MirrorAtaiLangmann}. In the present normalization
the identity reads
\begin{equation}\label{eq:mirror-ecm-heat-kernel}
 \bigl(H_r(A)-H_{r-1}(B)-m h^2D\bigr)\mathcal K(A,B)=0 .
\end{equation}
Combine the entries of $A,B$ into variables $z_i$, with charges $\sigma_i=1$
on $A$ and $-1$ on $B$. On the interior, logarithmic differentiation
of the kernel gives
$\partial_i\log\mathcal K=-m\sigma_i\sum_{j\ne i}\sigma_j L(z_i-z_j)$.
Use two theta identities. The Fourier series of $e^{hx/2}\Theta_\omega(e^{-hx})$,
divided by its derivative at zero, gives
\[
 T''(x)/T(x)=2h^2D\log T(x)+3C .
\]
For three distinct indices write $L_{ij}=L(z_i-z_j)$. The Weierstrass
addition formula $(\zeta(u)+\zeta(v)-\zeta(u+v))^2
=\wp(u)+\wp(v)+\wp(u+v)$, with $L(x)=\zeta(x)+Cx$, gives
\[
 2\bigl(L_{ij}L_{i\ell}+L_{ji}L_{j\ell}+L_{\ell i}L_{\ell j}\bigr)
 =\sum_{\{d,e\}\subset\{i,j,\ell\}}
      \left(\frac{T''(z_d-z_e)}{T(z_d-z_e)}-C\right).
\]
In the sum $\sum_i\sigma_i\partial_i^2\mathcal K/\mathcal K$,
this replaces each product involving three indices by pair terms.
With $M=\sum_i\sigma_i$, the coefficient of $T''/T$ for the
pair $i,j$ is $m^2 M\sigma_i\sigma_j$, and that of $L'$ is
$-k m(\sigma_i+\sigma_j)$. Substitution of the heat identity leaves
a scalar $m^2 C M(M^2-1)$. Here $M=1$, so the scalar vanishes and
the modulus term is $-2m h^2D\log\mathcal K$.
This proves \eqref{eq:mirror-ecm-heat-kernel}.

We justify differentiation and integration by parts first for real $k>3$.
On a bounded interlacing region let $\delta$ be the smallest gap
between successive entries of the merged row. The expression inside
the power in $\mathcal K$ is $O(\delta)$, uniformly up to simultaneous
collisions. To see this, replace each $T(x)$ by $x$ for the estimate
(their ratio is bounded above and away from zero). Each distance in the
merged row is comparable to the largest consecutive gap it contains.
Split the row recursively at its largest gap. The exponent of that gap
from pairs across a split is minus the product of the two sums of
charges on either side of the split. The charges alternate, so this
exponent is zero or one. A cluster consisting only of minimum gaps
contains a two-point split, contributing one power of $\delta$.
The remaining factors are bounded. Logarithmic derivatives of order
$j=1,2$ cost at most $O(\delta^{-j})$.
Thus $\mathcal K$ and its first two derivatives extend by zero
continuously across the boundary for $m>2$. The same estimates apply
to every link in the finite array. At a fixed compact set of top rows
all integration variables then lie in a common bounded set.
The terms involving inverse-square potentials are locally integrable
by the same bound. These observations allow derivatives to pass under
the integrals and give integration by parts without boundary terms.

The kernel is invariant under simultaneous translation of the two
rows, hence $\sum_i\partial_{a_i}\mathcal K=-\sum_j\partial_{b_j}\mathcal K$.
Using this equality on differentiating the exponential, and integrating
by parts in $B$, gives for the integral operator $J_r(c_1)$ above
\[
 (H_r-m h^2D)J_r(c_1)f
    =J_r(c_1)(H_{r-1}-m h^2D)f
       -\tfrac12 c_1^2 J_r(c_1)f .
\]
The two occurrences of $D$ implement the product rule on the kernel
and the input. Starting with $e^{-a c}$ gives
\eqref{eq:mirror-ecm-heat} by induction.

Finally, pair the identity with a smooth test function supported on
strictly ordered top rows. Both sides are holomorphic in $k$ for
$\operatorname{Re} k>0$. Indeed, on compact parameter sets the product
of link weights is bounded in absolute value by a constant times the
real weight at a fixed $0<k_0\le\operatorname{Re} k$: the ratios
of $T(x)$ to $x$ are bounded on the integration region, and the
ratios of products of distances at each link are bounded by the preceding
gap estimate. The dominating integral is finite, uniformly on this
support, by the Dixon-Anderson normalization. The same argument on
a smaller disk in $\omega$ applies to its derivatives by Cauchy's
formula. Continuation proves the distributional identity for every
real $k>0$. It holds classically in the interior: the wave and all
its modulus derivatives are locally bounded, and applying interior
elliptic regularity to the identity and its modulus derivatives
successively gives smoothness in the top labels.
\end{proof}

For two particles let $x=a_1-a_2$, $s=c_1-c_2$ and remove the center
factor $e^{-(a_1+a_2)(c_1+c_2)/2}$ from $\Psi_2$. Denote the
remaining wave by $\psi(x;s)$. Its equation is
\[
 \left[-\partial_x^2-k(k-1)L'(x)
       -(k-1)h^2\omega\partial_\omega\right]\psi
       =-\tfrac14s^2\psi .
\]
At $k=1$ the heat term and the potential vanish for every $\omega$.
In every rank $\Psi_N$ is then proportional, by a factor independent
of $A$, to $\det[e^{-a_i c_j}]$ at distinct $c_j$ and the normalized
wave extends to coincident $c_j$ by taking limits. At $\omega=0$ the
wave is holomorphic in $\omega$, so $D\Psi_N$ vanishes there for every
$k>0$. Since $-L'(x)=(h/2)^2/\sinh^2(hx/2)$ on that boundary,
\eqref{eq:mirror-ecm-heat} gives the stationary hyperbolic
Calogero-Moser equation in the spectral labels.

%% file: sections/rep-4.tex
\subsubsection{The spherical action and its polynomial filtration}
The limit in \eqref{eq:dual4-rational-reflection} takes place inside
a concrete algebra. Over the field of rational functions in $c$ take
the crossed product by the translations $U_i$ and permutations, and
complete in $\omega$. With $e=(N!)^{-1}\sum_{\sigma\in S_N}\sigma$,
the spherical corner acts on symmetric rational functions. The
coefficients of \eqref{eq:qup-dualcm} are permutation invariant, and
the elements $e C_0^{-1}C_r e$ in this corner commute by
Corollary~\ref{cor:dual-cm-ordered}. Localization allows arbitrary
poles. We will characterize the formal spherical image inside this
larger algebra by a commutator condition in
Proposition~\ref{rep:46-test}. A polynomial description of the
ambient action uses the longest divided difference
$\partial_{w_0}=\Delta(c)^{-1}\operatorname{Alt}$. Directly from
\eqref{eq:qup-dualcm},
\[
 C_r e=\frac1{N!}\partial_{w_0}
 \sum_{|n|=r}\omega^{d(n)}\Delta(c+gn)U^n e .
\]
Indeed the sum on the right has alternating output. This realizes
the modes using translations, polynomials and divided differences.
Selecting the spherical image inside this algebra depends on $g$.

The particle action retains a polynomial module from
Section~\ref{rep:2}, but its spectrum changes in the limit. Define
\[
 b_r=\sum_{|n|=r}\omega^{d(n)},\qquad
 \sum_r(-z)^r b_r=\Theta_\omega(z)^N.
\]
On $\mathbb C[c_1,\ldots,c_N]^{S_N}[[\omega]]$ the $C_r$ preserve
the filtration by total degree. On each graded piece
\begin{equation}\label{rep:4-graded}
 \operatorname{gr} C_r=b_r\,\mathrm{id},\qquad
 \operatorname{gr}(C_0^{-1}C_r)=\frac{b_r}{b_0}\,\mathrm{id}.
\end{equation}
Indeed for a symmetric polynomial $f$ of degree $d$, the sum
\[
 \sum_{|n|=r}\omega^{d(n)}\Delta(c+gn)f(c+hn)
\]
is alternating coefficientwise, so is divisible by $\Delta(c)$.
Its component of degree $d+\binom N2$ is $b_r\Delta(c)$ times the
top homogeneous part of $f$. This proves the assertion for $C_r$.
The inverse preserves the filtration because $C_0=1+O(\omega)$.

In two particles take $u=c_1-c_2$ and
$b'_r=\sum_{|n|=r}\omega^{d(n)}(n_1-n_2)^2$, where the prime
denotes a moment. Pairing $n$ with its transposition gives
\[
 C_r 1=b_r,\qquad C_r u^2=b_r u^2+h(h+2g)b'_r .
\]
Indeed the even part in $m=n_1-n_2$ of
$(1+gm/u)(u+hm)^2$ is $u^2+h(h+2g)m^2$.
On the span of $1,u^2$ the normalized first mode therefore has
a nontrivial Jordan block for generic parameters. Its off-diagonal
entry is
\[
 h(h+2g)\frac{b'_1 b_0-b_1 b'_0}{b_0^2}
 =2h(h+2g)+O(\omega).
\]
In particular the independent relative energies of
Theorem~\ref{thm:oval-four-joint-wave} cannot be obtained on
bounded-degree polynomials. The character in \eqref{rep:4-graded}
is the value of \eqref{eq:oval-four-branch-pencil} at $a_i=0$
for all $i$. Here we only evaluate the theta quotient, so the
coincident labels do not require extending the integral formula. To obtain distinct $a_i$ one scales
the partition labels to infinity. This is why the limiting
representation uses the entire functions
\eqref{eq:oval-four-interlacing-wave}.

\subsubsection{A restriction on a realization by Cherednik operators}
There is a further distinction from the rational Ruijsenaars
boundary. One might try to form the elliptic current by applying
theta functions to the same commuting translations in the
Cherednik representation that diagonalize the boundary family.
Any such symmetric functional calculus would commute with the
boundary Hamiltonians. We can test this already in rank two.

Write $L=C_1|_{\omega=0}$, $B=[\omega]C_0$. For $N=2$ the shifts
of $L$ are $(1,0),(0,1)$, and those of $B$ are $(1,-1),(-1,1)$.
Since $[\omega]C_1=0$,
\[
 [\omega]\,[C_0^{-1}C_1,L]=(LB-BL)L .
\]
Only one sequence of shifts in each of the two products contributes
to $U_1^3 U_2^{-1}$. Its coefficient is
\begin{align*}
 &\left[\left(1+\frac gu\right)\left(1+\frac{2g}{u+h}\right)
       -\left(1+\frac{2g}u\right)\left(1+\frac{g}{u+2h}\right)\right]
       \left(1+\frac{g}{u+3h}\right)\\
 &\qquad=\frac{2gh(g-h)}{u(u+h)(u+2h)}
       \left(1+\frac{g}{u+3h}\right).
\end{align*}
This is generically nonzero. It is detected on symmetric functions,
since at a generic $u$ the translated arguments have distinct
squares and one can interpolate in $u^2$. The obstruction vanishes
at the free conjugation point $g=h$. In general an identification
with a spherical family must also deform the commutative subalgebra
or the representation. The ordered reflection factors of
\cite{DualCMGZ} permit just such a change. On the opposite side,
Section~\ref{rep:6} derives the ordinary elliptic family from the
spherical Cherednik sheaf.

\subsubsection{Changing the interlacing measure}
\label{rep:46-change}
The change of representation can be read off from
\eqref{eq:oval-four-branch-tilt}. Keep the common translation and
work over $\mathbb C(h,g)[[\omega]]$, with $k=g/h$. Use the graded
Cherednik algebra $H_N^{\rm gr}$ of Section~\ref{low:7}, with its
parameters $d,c$ equal to $h,g$ respectively and variables $w_i=c_i$.
Write $\mathsf U_i$ for its commuting translations in \eqref{low:graded},
to distinguish them from the bare shifts $U_i$ of \eqref{eq:qup-dualcm}.
Let $e$ be its group average, $\mathscr S_N=eH_N^{\rm gr}e$ and
$\rho_7$ its rational difference representation. For symmetric Laurent
$f$ use
\[
 \mathcal R_N(f)=\left.\rho_7(f(\mathsf U))\right|_{\rm sym}.
\]
Use the scalar shift formulas \eqref{low:rrsrest} for elementary
symmetric functions and the inverse total shift for $e_N^{-1}$.
These specify the operators uniquely since symmetric polynomials
separate finitely many distinct translated orbits at generic $c$.

Set $Y_i=e^{-ha_i}$ and define the symmetric Laurent series $m_j$
by
\begin{equation}\label{rep:46-modes}
 d_Y(z)=\prod_i\Theta_\omega(zY_i),\qquad
 \sum_{j\in\mathbb Z}(-z)^j m_j(Y)
 =\frac{d_Y(z)}{[z^0]d_Y(z)} .
\end{equation}
Thus $m_j=e_j+O(\omega)$ for $1\le j\le N$, and
$m_N=e_N$ by translating every summation index by one.

\begin{theorem}\label{rep:46-action}
For every $N$ there is a permutation-invariant rational difference
operator $W_N=1+O(\omega)$, with finitely many shifts at each order,
such that
\begin{equation}\label{rep:46-H}
 H_j:=C_0^{-1}C_j=W_N\mathcal R_N(m_j)W_N^{-1},
       \qquad j\in\mathbb Z .
\end{equation}
The algebra
\begin{equation}\label{rep:46-image}
 \mathcal A_{4,N}=W_N\,\rho_7(\mathscr S_N)[[\omega]]\,W_N^{-1}
\end{equation}
is the spherical image of a faithful ordered action of
$H_N^{\rm gr}[[\omega]]$ on polynomials completed in $\omega$.
The ordered action has relations \eqref{low:graded} with the group
and coordinate relations of Section~\ref{low:7}, and the corresponding
topological Poincar\'e-Birkhoff-Witt basis. The operator $W_N$
preserves the filtration on symmetric polynomials and is the identity
on its associated graded.
\end{theorem}

For two rows put $R=(1+g/u)U_1+(1-g/u)U_2$, $T=U_1U_2$, $u=c_1-c_2$.
The first terms are
\begin{align*}
 W_2&=1+\omega(k-1)(R-U_1-U_2)RT^{-1}+O(\omega^2),\\
 H_1&=W_2\bigl(R-\omega(R^3T^{-1}-2R)+O(\omega^2)\bigr)W_2^{-1},
 \qquad H_2=T .
\end{align*}
The change of basis contributes already at first order.
Proposition~\ref{rep:wall} describes a wall at which
the two spherical images differ.

\begin{proof}
Write $p_m(Y)=\sum_i Y_i^m$ and $d_m=\omega^m/(m(1-\omega^m))$ for
$m>0$. At a link $B\prec A$ with $r$ entries in $A$ and $r-1$ in
$B$, put $Z_j=e^{-hb_j}$. The ratio of \eqref{eq:oval-four-branch-tilt}
to its value at $\omega=0$ is
\begin{equation}\label{rep:46-tilt}
 K_r(Y,Z)=\exp\left((k-1)\sum_{m>0} d_m
  \big[(p_m(Y)-p_m(Z))(p_{-m}(Y)-p_{-m}(Z))-1\big]\right).
\end{equation}
Indeed the product for theta gives
$\log(b_\omega(x)/b_0(x))=-\sum_{m>0}d_m(e^{hmx}+e^{-hmx}-2)$.
Combining the mixed and same-row pairs gives the displayed expression,
where the $1$ is the square of the difference of the row lengths.

Expand $K_r$ coefficientwise in finite sums of products $f(Y)q(Z)$
symmetric in each row. With the superscript $\mathrm{tail}$ denoting
the variables $c_2,\ldots,c_r$, set
\begin{equation}\label{rep:46-W}
 W_1=1,\qquad
 W_r=W_{r-1}^{\rm tail}
 \sum_{f,q}\mathcal R_{r-1}^{\rm tail}(q)\mathcal R_r(f).
\end{equation}
The sum includes the coefficients and powers of $\omega$ in $K_r$.
Bilinearity makes the formula independent of the chosen expansion.
For $r=2$ the first-order term divided by $k-1$ is
$p_1(Y)p_{-1}(Y)-Zp_{-1}(Y)-Z^{-1}p_1(Y)$, giving the asserted
$W_2$. All terms have total shift zero.

Take $h,k>0$ and use the unnormalized $F_r$ of
\eqref{eq:oval-four-interlacing-wave}, indicating its
parameter by $F_{r,\omega}$. Put
$\Psi_{r,\omega}=|\Delta(A)|^k F_{r,\omega}$. We claim
\begin{equation}\label{rep:46-Wkernel}
 \Psi_{r,\omega}=W_r\Psi_{r,0}.
\end{equation}
By induction replace $F_{r-1,\omega}$ by
$W_{r-1}^{\rm tail}F_{r-1,0}$. The multiplier $q(Z)$ passes through
$W_{r-1}^{\rm tail}$ and acts on $F_{r-1,0}$ by
$\mathcal R_{r-1}^{\rm tail}(q)$, by
Theorem~\ref{thm:oval-four-joint-wave} at zero. Both tail operators
pass through the exponential and the integral. The remaining factor
$f(Y)$ acts on $F_{r,0}$ by $\mathcal R_r(f)$. This proves
\eqref{rep:46-Wkernel} in the order written. At each coefficient
there are only finitely many shifts, and the tilt expansion is
uniform on arrays of bounded span for sufficiently small $|\omega|$.

For any finite set of shifts the functions
$\Psi_{r,0}(A;c+hn)$ of $A$ are linearly independent at generic
real $c$. They are nonzero by positivity and have distinct
eigenvalues $-\tfrac12\sum_i(c_i+hn_i)^2$ for the same label
Hamiltonian by Theorem~\ref{thm:mirror-ecm-heat} at $\omega=0$.
That proof uses only the integral and the theta addition formula.
Thus \eqref{rep:46-Wkernel} and symmetry in $c$ give permutation
invariance of $W_r$, by comparing each coefficient with its conjugate
under a permutation. The same separation applied to
\eqref{eq:oval-four-branch-pencil} gives \eqref{rep:46-H}.
All rational shift identities extend to generic parameters.

In \eqref{rep:46-W} apply the full-rank operator first. The remaining
operators preserve polynomiality and symmetry in the tail variables.
By permutation invariance the output on a symmetric polynomial is
symmetric in all variables. Each $\mathcal R_r(f)$ preserves the
degree filtration and acts on its associated graded by $f(1^r)$,
as follows on the elementary generators from \eqref{low:rrsrest}.
Now $K_r(1^r,1^{r-1})=1$, proving the assertion about $W_N$.

Finally let $E=\rho_7(e)$ be the average of the products of the
operators \eqref{low:demazure} on all polynomials. Its image is the
symmetric subspace. Choose the identity on $\ker E$ and define
\begin{equation}\label{rep:46-ordered}
 \widehat W_N=1-E+W_NE,\qquad
 \rho_4(A)=\widehat W_N\rho_7(A)\widehat W_N^{-1}.
\end{equation}
Use $W_N^{-1}$ in the same formula for the inverse. This conjugation
fixes $E$ and the finite group operators since $S_i E=E S_i=E$.
Faithfulness and the ordered basis $w^\alpha S_\sigma\mathsf U^\beta$,
$\alpha\in\mathbb N^N$, $\beta\in\mathbb Z^N$, follow from
Section~\ref{low:7} and \cite[\S1.2]{Oval7SV} coefficientwise.
Its spherical restriction is \eqref{rep:46-image}.
\end{proof}

The extension on the complementary summand is a choice.
Theorem~\ref{rep:46-nil} compares this choice with the individual
reflection factors of \cite{DualCMGZ}. On symmetric functions the
following criterion specifies the image inside the localized shift algebra.

\begin{proposition}\label{rep:46-test}
A permutation-invariant rational shift sum with finitely many shifts
at each order belongs to $\mathcal A_{4,N}$ if and only if, modulo
each $\omega^d$, all sufficiently long iterated commutators with
$H_{j_1},\ldots,H_{j_b}$ vanish for every choice $1\le j_i\le N$.
\end{proposition}
\begin{proof}
The formal change from $e_j$ to $m_j$ is invertible order by order,
since it is the identity at zero and fixes $e_N$. The identity
$[T^{-1},A]=-T^{-1}[T,A]T^{-1}$ permits inverse determinants.
All spectral elements commute, so iterating the product rule shows
that the same commutator bound holds for Laurent polynomial expressions
in them modulo each $\omega^d$. Conjugating by $W_N^{-1}$ reduces the
test to each coefficient against all $\mathcal R_N(f)$.

Scale $c\mapsto\lambda c$. In the top homogeneous term $a(c,Y)$
of a rational shift sum replace $U^n$ by $Y^n$. The highest possible
term in the commutator with $\mathcal R_N(f)$ on the left, one
degree lower, is
\[
 h\sum_i (Y_i\partial_{Y_i}f)\,\partial_{c_i}a .
\]
The subleading coefficients of $\mathcal R_N(f)$ cancel because the
top shift symbols multiply commutatively. The displayed term comes
from translating the coefficients of $a$. The gradients of $e_j$
span generically, so a bound $b+1$ forces every derivative of $a$
of order $b+1$ in $c$ to vanish. Hence $a$ is polynomial in $c$ of
degree at most $b$. Lift this invariant symbol by spherical PBW.
Indeed $e\,w^\alpha\mathsf U^\beta e$ gives the simultaneous orbit
average of $c^\alpha Y^\beta$, since the leading reflections are
ordinary permutations and the leading $\mathsf U_i$ are bare shifts.
Subtract and repeat in smaller degree. The test persists since
commutators with $\mathcal R_N(f)$ lower PBW degree in $w$ by one.
A nonzero negative degree is impossible by the polynomial conclusion.
This gives necessity and sufficiency.
\end{proof}

\begin{corollary}\label{rep:46-wall}
Write $M_r$ for multiplication by $e_r(c)$. In $\mathcal A_{4,N}$ the sum $\sum_i c_i$ acts by ordinary
multiplication. None of the unchanged multiplication operators
$M_r$ for $2\le r\le N$ belongs to this image at generic parameters.
\end{corollary}
\begin{proof}
The sum commutes with $W_N$ since the total shifts are zero.
At $c_1-c_2=-g$ and $n=e_1-e_2$, \eqref{rep:46-W} gives
\[
 [\omega U^n]W_N=
 \prod_{j>2}\left(1-\frac{g}{c_2-c_j}\right)
             \left(1+\frac{g}{c_1-c_j}\right).
\]
Indeed tail terms alone cannot shift row one. The full-rank term
$\mathcal R_N(p_1p_{-1})$ vanishes here by
Proposition~\ref{rep:wall}. The only remaining contribution is
$-(k-1)\mathcal R_{N-1}^{\rm tail}(p_{-1})\mathcal R_N(p_1)$,
whose scalar from rows one and two is
$-(k-1)(1+g/(h-g))=1$. If $M_r$ belonged to the image, the
coefficient of $\omega$ in $W_N^{-1}M_rW_N$ would satisfy the same
wall vanishing. Its coefficient at $U^n$ is instead the displayed
product times
\[
 e_r(c)-e_r(c+hn)=h(h-g)e_{r-2}(c_3,\ldots,c_N),
\]
generically nonzero.
\end{proof}

\input{sections/rep-daha-4}

\subsubsection{Additive omitted columns and the corrected coordinates}
\label{rep:46-columns}
The same change of basis transports the omitted columns from
Section~\ref{rp:dynamical:strips}. The specialization $s^2=\omega$
makes the two halves of the theta expansion symmetric. Define
\begin{align}
 L_r(s)&=\sum_{n\in\mathbb Z^N}(-1)^{|n|}s^{\sum_i n_i^2}
  \frac{\Delta(c+gn)}{\Delta(c)}e_r(c+gn)U^n,
 & B_r^{\rm add}(s)&=L_0(s)^{-1}L_r(s).\label{rep:46-L}
\end{align}
In particular $L_0$ is the whole current at $s$, whereas $C_0$ is
its zeroth mode. Both have invertible constant term. Put
\begin{align}
 D_s(Y)&=\prod_i\theta(sY_i;\omega)^{k-1},\qquad
 \theta(v;\omega)=(v;\omega)_\infty(\omega/v;\omega)_\infty,
 \nonumber\\
 \mathcal T&=k(1-k)\sum_{m>0}d_m
   \operatorname{ad}_{\mathcal R_N(p_m)}
   \operatorname{ad}_{\mathcal R_N(p_{-m})},
 \qquad\operatorname{ad}_A B=[A,B].
 \label{rep:46-correction}
\end{align}
The powers use the branch with constant term one in $s$.
Each double commutator lowers the degree in $w$ by at least two,
so $\exp(\mathcal T)M_r$ stops after $\lfloor r/2\rfloor$ steps.

\begin{proposition}\label{rep:46-omitted}
With $G_s=W_N\mathcal R_N(D_s)W_N^{-1}$ the corrected operators
satisfy
\begin{equation}\label{rep:46-B}
 \overline B_r:=G_s^{-1}B_r^{\rm add}(s)G_s
       =W_N\big(\exp(\mathcal T)M_r\big)W_N^{-1}.
\end{equation}
They are defined over $\mathbb C(h,g)[[\omega]]$ and freely generate
a completed commutative polynomial algebra for $1\le r\le N$.
Together with
$H_1,\ldots,H_N,H_N^{-1}$ they topologically generate
$\mathcal A_{4,N}$.
\end{proposition}
\begin{proof}
\emph{The finite branching formula.}
We first verify that the change of basis
$J P_\lambda^0=J_\lambda P_\lambda^\omega$ of \eqref{rp:miki:J}
has a finite shift expansion at each order, with limit $W_N$.
Take a parent and child partition $\lambda,\nu$ of lengths $r,r-1$
and put $V_i=t^{r-i}Q^{\lambda_i}$, $Z_j=t^{r-1-j}Q^{\nu_j}$.
At each $m>0$ abbreviate
\[
 u=Q^m,\quad v=t^m,\quad y_i=V_i^m,\quad z_j=Z_j^m,\quad
 a_m=d_m\frac{u-v}{1-u}.
\]
Write $\delta$ for subtraction of the value with both partitions
empty. The logarithm of the elliptic branching coefficient divided by
the one at zero is the sum over $m>0$ of
\[
 a_m\,\delta\left[
 \sum_{i<j}\left(\frac{y_i}{v y_j}+\frac{y_j}{y_i}\right)
 +\sum_{i<j}\left(\frac{z_i}{z_j}+\frac{z_j}{v z_i}\right)
 -\sum_{i,j}\left(\frac{y_i}{v z_j}+\frac{z_j}{y_i}\right)\right].
\]
Indeed the factor of length $d$ with offset $k(j-i)$ in the proof
of Theorem~\ref{thm:oval-four-joint-wave} contributes
$a_m[v^{j-i}(u^d-1)+v^{i-j-1}(u^{-d}-1)]$ by geometric summation.
Insert the four lengths there with signs $+,+,-,-$.
Summing the logarithm of the square root in \eqref{rp:miki:J}
over each gap gives
\[
 \log J_\lambda=\sum_{m>0}\frac{a_m(1-v^{-1})}{2}\,
   \delta\!\sum_{i<j}(y_i/y_j-y_j/y_i).
\]
Thus multiplying the branching ratio by $J_\lambda/J_\nu$ gives
a separately symmetric function with logarithm
\begin{equation}\label{rep:46-sym}
 \sum_{m>0} a_m\,\delta\left[
 \tfrac{1+v^{-1}}2(P_+P_-+Z_+Z_-)-v^{-1}P_+Z_--Z_+P_-\right],
\end{equation}
where $P_\pm=\sum_i y_i^{\pm1}$ and $Z_\pm=\sum_j z_j^{\pm1}$.

Use the exponential of \eqref{rep:46-sym} in the recursion
\eqref{rep:46-W} with the Macdonald spectral action in place of
$\mathcal R$. The branching rule proves inductively that this
operator is $J$. The child uses the last $r-1$ variables and
commutes with the power of the first. Symmetric polynomials
separate the finitely many shifted tuples at generic positions.
Under $X_i=e^{-\epsilon c_i}$, $Q=e^{-\epsilon h}$,
$t=e^{-\epsilon g}$, the operators tend to $\mathcal R$ by
\eqref{low:rrsrest}, $a_m$ tends to $(k-1)d_m$ and
\eqref{rep:46-sym} to $\log K_r$. Hence $J$ tends to $W_N$.

\emph{The strip calculation.}
Write $B_j(s)=A(s)^{-1}A^{\widehat{N-j}}(s)$, omitting the scalar
$Z_j(s)^{-1}$ of \eqref{rp:dynamical:Bop}. On a strip with row set $I$,
the coefficient of $J^{-1}B_j(s)J$ in the monic Macdonald basis
is the coefficient of multiplication by $e_j(X)$ times
\[
 \prod_{i\in I}\frac{\theta(tsV_i;\omega)}{\theta(QsV_i;\omega)}
 \prod_{i\in I,l\notin I}
   \sqrt{\frac{R_\omega(V_i/V_l)}{R_0(V_i/V_l)}} .
\]
Indeed divide the coefficient in Theorem~\ref{rp:dynamical:global}
by $J_{\lambda+e_I}/J_\lambda$ and its trigonometric Pieri
coefficient. Internal gaps are unchanged.

Use Macdonald spectral operators $p_m$ with eigenvalues $p_m(V)$
and let $F_m=\operatorname{ad}_{p_m}/(Q^m-1)$, $m\ne0$.
On this strip $F_m$ multiplies by $\sum_{i\in I}V_i^m$.
Write $P_m^R$ for right multiplication by $p_m$.
All these operations commute. By the product for theta the logarithm
of the factor above is the action of
\begin{align*}
 &-\tfrac12\sum_{m>0}d_m (v+u/v-1-u)
 \big[F_m P_{-m}^R+u^{-1}F_{-m}P_m^R-(1+u^{-1})F_mF_{-m}\big]\\
 &\qquad-\sum_{m>0}\frac{s^m}{m(1-\omega^m)}
 \sum_{\ell=\pm m}(t^\ell-Q^\ell) F_\ell .
\end{align*}
The first line sums over pairs crossing the strip, the second over
its individual rows. Crucially this operation is independent of $j$.
Before applying its exponential, form the combination of multiplication
operators corresponding to
\[
 \sum_{j=0}^r(-\epsilon)^{-r}(-1)^{r-j}
          \binom{N-j}{r-j}e_j(X)=e_r((X-1)/(-\epsilon)).
\]
This has limit $M_r$. In the alternant numerator the same combination
inserts $e_r((t^n X-1)/(-\epsilon))$ by the elementary alternant
formula. After replacing $\theta$ by $\Theta_\omega$ in both alternants, the common scalar cancels. Dividing both on the left by $\Delta(X)$ gives
$L_r,L_0$ in the limit, since
$\Delta(t^n X)/\Delta(X)\to\Delta(c+gn)/\Delta(c)$ and
$(-s)^{|n|}\omega^{d(n)}=(-1)^{|n|}s^{\sum n_i^2}$.

Since $v+u/v-1-u=O(\epsilon^2)$ the terms linear in $F$ in the
first line vanish. The coefficient of the double commutator tends to
$k(1-k)d_m$. The second line tends to
$\operatorname{ad}_{\log\mathcal R_N(D_s)}$. After these scalar
cancellations each operator in the exponent has a regular
coefficientwise limit. Undoing the conjugation by $J$ therefore
gives \eqref{rep:46-B}. Commutativity at fixed $s$ follows by
taking the same limit of the commuting operators $B_j(s)$ of
Proposition~\ref{rep:strip-pairing}. The passage to shift coefficients
uses interpolation on distinct translated tuples. It is finite at
each order in $s$ by the bound $\sum_i n_i^2$ and inversion of
$L_0=1+O(s)$. Algebraic independence follows by taking the first
nonzero coefficient of a putative relation at $\omega=0$, where
the operators are the elementary multipliers.
Finally the indicated generators are in \eqref{rep:46-image}
and reduce to the two generating spherical subalgebras of
Proposition~\ref{low:kernel} at zero. Successively lifting the
remainder at every order proves topological generation.
\end{proof}

For a direct test on the additive determinant, set $c_1-c_2=-g$.
For $2\le r\le N$ one finds
\[
 [s^2 U_1U_2^{-1}]B_r^{\rm add}(s)
   =h(g-h)e_{r-2}(c_3,\ldots,c_N).
\]
In $L_0B_r^{\rm add}=L_r$ the two ways to split this translation
start with $e_1$ or $-e_2$, both of weight zero there. The direct
coefficient of $L_0$ is $-1$, since $c+g(e_1-e_2)$ interchanges
the first two entries. The answer is therefore
$e_r(c+h(e_1-e_2))-e_r(c)$. At $g=h$ one has $L_r=L_0M_r$
identically.

In rank two, with $R,T$ as above,
\[
 \overline B_2=W_2\left[c_1c_2+
 g(g-h)\sum_{m>0}\frac{m\omega^m}{1-\omega^m}
 \mathcal R_2\big((Y_1/Y_2)^m+(Y_2/Y_1)^m\big)\right]W_2^{-1}.
\]
For example $\mathcal R_2(Y_1/Y_2+Y_2/Y_1)=R^2T^{-1}-2$.
At $g=h$ both the basis change and the potential correction disappear.
Section~\ref{rep:46-opposite} identifies the family
$\overline B_r$ with the ordinary elliptic integrals across the kernel.

%% file: sections/rep-daha-4.tex
\subsubsection{Mixed relations and the centralizer of the dual Hamiltonians}
\label{sec:dual-cm-daha-centralizer}
Which observables preserve every joint energy? We answer first
before taking the spherical corner. Work formally over
$K=\mathbb C(h,g)$ with the realization~\eqref{rep:46-ordered}.
To display the two orderings write
\[
 \widehat c_i=\rho_4(w_i),\qquad
 \widehat U_i=\rho_4(\mathsf U_i),\qquad
 S_{ij}=\rho_4(S_{ij}).
\]
In the last expression we use the same letter for the transposition
and its image. The $\widehat c_i$ commute, as do the invertible
$\widehat U_i$. The finite group permutes the $\widehat U_i$,
and
$S_{i,i+1}\widehat c_i=\widehat c_{i+1} S_{i,i+1}+g$.
The cross relation for any Laurent polynomial $f$ is
\begin{equation}\label{eq:dual-cm-mixed-law}
 [\widehat c_i,f(\widehat U)]
 =-h(\mathsf U_i\partial_{\mathsf U_i}f)(\widehat U)
 +g\sum_{j\ne i}\widehat U_{\min(i,j)}
 \left(\frac{f-s_{ij} f}{\mathsf U_j-\mathsf U_i}\right)(\widehat U)
 S_{ij}.
\end{equation}
Here $s_{ij} f$ permutes the indeterminates of $f$. The quotient
is Laurent polynomial, including for negative powers. To prove the
formula, check $f=\mathsf U_a$ by~\eqref{low:graded}. The difference
quotient of a product $f q$ is that of $f$ times $s_{ij}q$ plus
$f$ times that of $q$. Thus the right hand side is a derivation,
including on inverses. This also proves the formula coefficientwise
for Laurent series in the sense of~\eqref{rep:46-modes}.

In two particles the two commutators with $\widehat c_1$ are
$-h\widehat U_1-g\widehat U_1S_{12}$ and
$g\widehat U_1S_{12}$. In the sum the reflection cancels.
For general $N$, symmetry of $m_j$ gives
\begin{equation}\label{eq:dual-cm-energy-gradient}
 [\widehat c_i,m_j(\widehat U)]
 =-h(\mathsf U_i\partial_{\mathsf U_i}m_j)(\widehat U),\qquad
 \left[\sum_i c_i,H_j\right]=-hjH_j .
\end{equation}
For the second formula, the sum of the ordered coordinates is
unchanged by the conjugation, and $m_j$ is homogeneous of degree $j$.
The first equation concerns the ordered lift of the energy. Its
restriction to the image of $E$ is $H_j$ by~\eqref{rep:46-H}.

\begin{theorem}\label{thm:dual-cm-daha-centralizer}
For $h\ne0$ at generic parameters, the centralizer of the $N$
ordered energies $m_j(\widehat U)$, $1\le j\le N$, in the completed
ordered image~\eqref{rep:46-ordered} is
\[
 \bigl(K[\widehat U_1^{\pm1},\ldots,\widehat U_N^{\pm1}]
       \rtimes S_N\bigr)^{\wedge}_{\omega}.
\]
On the symmetric summand, the centralizer of $H_1,\ldots,H_N$
in $\mathcal A_{4,N}$ is the completed polynomial algebra on
$H_1,\ldots,H_{N-1},H_N^{\pm1}$. The same conclusion holds inside
the permutation-invariant rational difference operators with finite
shift support at each order in $\omega$.
\end{theorem}
\begin{proof}
The change $e_j\mapsto m_j$ is the identity modulo $\omega$ and
fixes $e_N$, so successive substitution gives its formal inverse.
It suffices to commute with the elementary symmetric functions of
the ordered translations. Undo the conjugation and filter by degree
in the $c_i$, working one coefficient of $\omega$ at a time.
The highest part of a word of degree $d$ has the form
$\sum_\sigma a_\sigma(c,\mathsf U)S_\sigma$, with $a_\sigma$
homogeneous of degree $d$ in $c$. For $d>0$ the degree $d-1$ part
of its commutator with $e_j(\mathsf U)$ has coefficients
\[
 -h\sum_i(\mathsf U_i\partial_{\mathsf U_i}e_j)
                                      \partial_{c_i}a_\sigma .
\]
Indeed commuting a translation polynomial back through a coordinate
costs one further degree. PBW independence separates the coefficients
of the permutations. For each permutation the matrix of the resulting
system has determinant
\[
 \det\bigl(\mathsf U_i\partial_{\mathsf U_i}e_j(\mathsf U)\bigr)_{j,i=1}^N
 =\left(\prod_i\mathsf U_i\right)
   \prod_{i<j}(\mathsf U_i-\mathsf U_j).
\]
It is invertible at distinct nonzero letters. Thus
each $a_\sigma$ is constant in $c$, impossible in positive degree.
This proves the ordered assertion by PBW, without inverting a
discriminant in the answer.

The energies commute with $E$. Hence an element of the corner
commuting with the compressed energies, extended by zero on
$\ker E$, commutes with their ordered lifts. Taking the corner
of the crossed product averages its coefficients and leaves
the symmetric Laurent algebra. The formal inverse substitution
now gives the assertion in the $H_j$, including the inverse of
the full translation $H_N$.

For the last assertion take an invariant rational difference operator
with finite shift support at each order. If it centralizes every
$H_j$, the commutator test of Proposition~\ref{rep:46-test} holds
with bound one at every order. That proposition puts the operator
in $\mathcal A_{4,N}$, where the spherical calculation applies.
\end{proof}

The ordered multiplicity can be seen on the translation torus.
Over a split unordered tuple of distinct nonzero values, the
fiber of the Laurent algebra over its invariants is the algebra of
functions on the $N!$ orderings. Its point idempotents and the
permutations give all matrix units in the crossed product. The
spherical idempotent has rank one on this module. This calculation
describes the centralizer over a generic character. It makes no
assertion of completeness of the continuous-label particle waves.

%% file: sections/rep-46-gz.tex
\subsubsection{The individual Grekov-Zotov factors}\label{rep:46-gz}
Write $\pi_{nh}$ for the cyclic operator~\eqref{low:demazure}
with step $nh$, and set
\[
 S_i^{[n]}=s_{i,i+1}+ng\partial_{i,i+1},\qquad
 R_{ab}^{[n]}=1+ng\partial_{ab}.
\]
Denote the factor at the original index $i$ by $A_{i'}(z)$ after
the reversal in~\eqref{eq:dual4-rational-reflection}. Its coefficients
are defined before taking the spherical restriction:
\begin{align}
 A_a(z)&=\sum_{n\in\mathbb Z}(-z)^n\omega^{n(n-1)/2} A_a[n],
 \nonumber\\
 A_a[n]&=R_{a,a-1}^{[n]}\cdots R_{a1}^{[n]}\,U_a^n\,
             R_{aN}^{[n]}\cdots R_{a,a+1}^{[n]} .
 \label{rep:46-mode}
\end{align}
Here $a$ decreases from $N$ to $1$ in the product. The factors
to the right of the shift come from the inverses in
\cite[(2.2)]{DualCMGZ}, since $(R_{ba}^{[n]})^{-1}=R_{ab}^{[n]}$.

For two particles let $u=c_1-c_2$ and $\partial=\partial_{12}$.
Then
\[
 A_1[n]=U_1^n(1+ng\partial)=\pi_{nh} S_1^{[n]},\qquad
 A_2[n]=(1-ng\partial)U_2^n=S_1^{[n]}\pi_{nh}.
\]
For symmetric $f$ put $f_{n,m}=U_1^n U_2^m f$. The action of
$A_2[m]A_1[n]$ on $f$ is
$f_{n,m}-mg(f_{n,m}-f_{m,n})/u$. Summing with the two theta
weights gives the coefficient $1+g(n-m)/u$ of $f_{n,m}$.
To test the other order, direct subtraction gives
\begin{align*}
 [A_1[n],A_2[m]] f
 &=\frac{(n-m)g}{u+nh}(f_{n,m}-f_{n+m,0})
       +\frac{mg}{u}(f_{n,m}-f_{m,n}),\\
 [A_1[n],A_2[m]]u^4&=-16nm(n-m)gh^2(u+mh).
\end{align*}
In particular $[\omega z^0][A_1(z),A_2(z)]u^4=-64gh^3$.
Even equal spectral parameters leave an order dependence.

\begin{theorem}\label{rep:46-gz-identification}
In every rank the individual modes are the graded Cherednik
translations at the simultaneously scaled parameters:
\begin{equation}\label{rep:46-word}
 A_a[n]=S_{a-1}^{[n]}\cdots S_1^{[n]}\,\pi_{nh}\,
                S_{N-1}^{[n]}\cdots S_a^{[n]}
       =\rho_7^{nh,ng}(\mathsf U_a).
\end{equation}
At $n=0$ the word means the identity. For $n\ne0$ put
$(D_n f)(c)=f(c/n)$. In terms of~\eqref{rep:46-ordered},
\[
 A_a[n]=D_n\widehat W_N^{-1}\rho_4(\mathsf U_a)
                       \widehat W_N D_n^{-1}.
\]
On symmetric functions the product $A_N(z)\cdots A_1(z)$ equals
$\mathcal C_{\omega,g,h}(z)$.
\end{theorem}
\begin{proof}
For $s_i=s_{i,i+1}$ one has
$R_{i,i+1}^{[n]}=s_iS_i^{[n]}$ and
$R_{i+1,i}^{[n]}=S_i^{[n]}s_i$.
Move the plain transpositions to the left in the right hand
product of~\eqref{rep:46-mode} for $a=1$. Conjugation simply
permutes both indices. This gives
\[
 A_1[n]=U_1^n s_1\cdots s_{N-1}S_{N-1}^{[n]}\cdots S_1^{[n]}
       =\pi_{nh}S_{N-1}^{[n]}\cdots S_1^{[n]} .
\]
In $S_a^{[n]} A_a[n] S_a^{[n]}$ the final pair reduces to $s_a$.
Moving it back through the shift and the other factors changes
the active letter to $a+1$. The initial pair gives
$R_{a+1,a}^{[n]}$. This proves the recursion and~\eqref{rep:46-word}.
Dilation scales each divided difference and each translation step
by $n$. This proves the comparison with $\rho_4$.

For the product take the indicated limit in
\cite[Theorem~2.1]{DualCMGZ}. At a fixed elliptic order only
finitely many modes occur. The scalar $t_{\rm GZ}^{n(i-1)}$
tends to one and each Vandermonde factor tends to
$1+g(n_a-n_b)/(c_a-c_b)$ in the reversed labeling. The identity
can first be applied to symmetric polynomials in
$(x_i-1)/\epsilon$ and then extended by interpolation at distinct
translated orbits. This gives the stated order and normalization.
\end{proof}

\subsubsection{The algebra generated before symmetrization}
The parameters in~\eqref{rep:46-word} depend on the mode. We
describe exactly how much has to be added to the ordered action
to accommodate the factors. Let $\mathcal N_N$ be the algebra
on polynomials generated over $\mathbb C(h,g)$ by
\[
     c_i,\qquad U_i^{\pm1},\qquad \partial_{i,i+1}.
\]
This is the divided difference representation of the extended
affine nil-Hecke algebra. In particular $s_i=1-(c_i-c_{i+1})
\partial_{i,i+1}$ belongs to it.

\begin{theorem}\label{rep:46-nil}
For $N\ge2$ and generic parameters, the smallest $\omega$-adically
closed algebra containing the action~\eqref{rep:46-ordered} and
the unweighted modes $A_a[1],A_a[-1]$ is
$\mathcal N_N[[\omega]]$. It contains every $A_a[n]$.
The same answer holds for the individual currents if the algebra
of their coefficients is saturated with respect to $\omega$.
For $n\ne0$ the bare operators $A_a[n]$ and $R_{ab}^{[n]}$
lie outside the original ordered image~\eqref{rep:46-ordered}.
\end{theorem}
\begin{proof}
The word formula puts all modes in $\mathcal N_N$.
To see that $\widehat W_N$ belongs to the completion, apply
\eqref{rep:46-W} on the right of $E$. The full set of variables
is symmetric at the first step, and each successive suffix is
symmetric when acted on. Each $\mathcal R_r(f)$ may therefore
be replaced there by the corresponding graded word on that suffix.
This proves the assertion for $W_NE$ and hence for $\widehat W_N$
and its formal inverse.

For the reverse inclusion reduce modulo $\omega$, where all $c_i$
are present. At fixed $n=\pm1$ the $A_i[n]$ commute and have
product $(U_1\cdots U_N)^n$, so both sets of inverses are available.
The mixed relation~\eqref{low:graded} gives
\[
 S_i^{[n]}=(ng)^{-1}A_i[n]^{-1}[c_i,A_{i+1}[n]].
\]
Taking their half-sum and their difference divided by $2g$ gives
$s_i$ and $\partial_{i,i+1}$. The first word in~\eqref{rep:46-word}
now gives $\pi_{\pm h}$, hence the bare translations. Successive
lifting in the closed algebra proves equality. Saturation means
that $\omega A$ in the algebra implies $A$ in it, as needed to
extract $A_i[-1]$ from the coefficient of $(-z)^{-1}$.

For nonmembership we use an ordered version of the wall in
Proposition~\ref{rep:wall}. In any boundary word the coefficient
of $U^m$ with final permutation the identity and $m_i>m_j$
vanishes at
\[
       c_i-c_j=-g-bh,\qquad b=\begin{cases}1&i<j,\\0&i>j.\end{cases}
\]
Indeed follow the original letters through the successive changes
of argument. If $p_i$ is the current position of letter $i$ and
$k_i$ its shift, the integer $k_i-k_j+[p_i<p_j]$ starts at $b$,
where the brackets denote the truth value. The cyclic operators
preserve it. Its first increase above $b$ requires the adjacent
swap $(j,i)$ with $k_i-k_j=b$. The swap coefficient is zero there.
All intermediate denominators are regular at a generic point of
the wall. Distinct affine permutations are independent on polynomials
by interpolation.

The same argument applies to a pure transposition $(i,j)$ with
$i>j$ and zero shifts. The integer increases from zero to one,
so this coefficient must vanish at $c_i-c_j=-g$. In either
orientation the coefficient of the swap in the bare reflection
factor is nonzero there for $n\ne0$.

In $A_a[n]$ the coefficient of $U_a^n$ with trivial permutation is
\[
 \prod_{j<a}\left(1+\frac{ng}{c_a-c_j}\right)
 \prod_{j>a}\left(1+\frac{ng}{c_a-c_j+nh}\right).
\]
Only the term using no swap contributes, since each other letter
occurs in at most one transposition with $a$. For $n>1$ take
$i=a$, $j\ne a$, and for $n<0$ take $j=a$, $i\ne a$.
The displayed coefficient survives at the corresponding wall.
This excludes these modes already modulo $\omega$.

Finally $E A_a[1] E$ restricts to $\mathcal R_N(e_1)/N$, by
conjugacy under the finite group. If $A_a[1]$ belonged to our
ordered image, the undeformed $\mathcal R_N(e_1)$ would belong
to~\eqref{rep:46-image}. Conjugating $H_1-\mathcal R_N(e_1)$ by
$W_N^{-1}$ would put its first coefficient in the boundary spherical
image. That coefficient is $[\omega]H_1$, contradicting
\eqref{rep:wall-add}.
\end{proof}
There is a useful formula for each reflection in the localized
ordered action. Put $u_i=c_i-c_{i+1}$. From
$1-S_i=(u_i-g)\partial_{i,i+1}$ one obtains
\[
 R_{i,i+1}^{[n]}=
 \widehat W_N^{-1}\left(1+ng
  \big(\rho_4(w_i-w_{i+1})-g\big)^{-1}
  \big(1-\rho_4(S_i)\big)\right)\widehat W_N.
\]
The inverse is taken in the rational operator algebra, with
constant term $(u_i-g)^{-1}$. Conjugate by plain permutations
to obtain all ordered pairs. This identifies the factors
individually and exhibits the denominator excluded by the wall
test. Section~\ref{rep:46-global} treats their changes of elliptic
lift.

%% file: sections/rep-46-blocks.tex
\subsection{The coproduct on ordered particle functions}
\label{rep:cm-blocks}
Splitting the particles and splitting their spectral points lead
to two descriptions of a coproduct. In the first the $c_i$ are
diagonal. In the second the $\mathsf U_i$ are diagonal when all
blocks are singletons. We begin with the particle description,
where the dilations of Theorem~\ref{rep:46-gz-identification}
are particularly simple. Section~\ref{rep:cm-factor} constructs the
elliptic coproduct and compares the two descriptions.

\subsubsection{Two particles}
Write $u=c_1-c_2$ and order the two lifts by the identity and
the transposition. A function is represented by the column with
entries $f(c_1,c_2)$ and $f(c_2,c_1)$. On this column we have
\begin{equation}\label{rep:cm-two}
 U_1\longmapsto\begin{pmatrix}U_1&0\\0&U_2\end{pmatrix},
 \qquad
 \partial_{12}\longmapsto
 \frac1u\begin{pmatrix}1&-1\\1&-1\end{pmatrix}.
\end{equation}
The second row uses the opposite sign of $u$ on the exchanged
lift. The matrix squares to zero. For $A_1[n]$ multiply the
$n$th power of the first matrix by the identity plus $ng$ times
the second. For $A_2[n]$ place the identity minus $ng$ times the
second matrix on the left of $\operatorname{diag}(U_2^n,U_1^n)$.
Discarding an off-diagonal entry would already change the product
of two reflections.

\subsubsection{The ordered block map}
Take a list $\pi$ of consecutive blocks of total length $N$.
Write $G=S_N$, $G_\pi=\prod_{A\in\pi} S_A$ and
$r_\pi=[G:G_\pi]$. Representatives $\sigma$ of $G/G_\pi$
preserve the order within each block. They will index both
rows and columns. Take the tensor product of the block algebras
$\mathcal N_{|A|}$ of Theorem~\ref{rep:46-nil} and adjoin the
multipliers
\begin{equation}\label{rep:cm-poles}
        (c_i-c_j+mh)^{-1},\qquad
        m\in\mathbb Z,\quad i,j\text{ in different blocks}.
\end{equation}
Use the algebra generated inside the rational shift and permutation
algebra, with only block permutations in the target. Denote it
by $\mathcal N_\pi^{\rm loc}$. Write $\operatorname{pr}_\pi$
for retention of the terms whose final permutation is in $G_\pi$.

\begin{theorem}\label{rep:cm-particle-cop}
There is a faithful unital homomorphism
\begin{align}
 \Delta^c_\pi:\mathcal N_N&\longrightarrow
          \operatorname{Mat}_{r_\pi}(\mathcal N_\pi^{\rm loc}),
 &(\Delta^c_\pi P)_{\sigma\tau}
     &=\operatorname{pr}_\pi(\sigma^{-1}P\tau).
 \label{rep:cm-particle}
\end{align}
The maps compose under refinement, with the product indexing of
the shuffles. They extend coefficientwise in $\omega$. For every
nonzero integer $n$ define $\delta_n$ by conjugation with $D_n$
of Theorem~\ref{rep:46-gz-identification}. Then
\begin{equation}\label{rep:cm-dilate}
               \Delta^c_\pi\delta_n(P)
                   =\delta_n^{\pi}(\Delta^c_\pi P),
\end{equation}
where the right side dilates every block by the same integer.
The degree-zero mode $A_i[0]$ goes to the identity matrix.
\end{theorem}
\begin{proof}
In the full rational crossed product use the $\sigma$ as a basis
of a free right module over the crossed product with group $G_\pi$.
Left multiplication has exactly the entries~\eqref{rep:cm-particle}.
This proves multiplicativity and faithfulness. The entry for a
multiplier or translation is diagonal, with the indices permuted
by $\sigma^{-1}$. For $\partial_{i,i+1}$ in column $\tau$ put
$a=\tau^{-1}i$, $b=\tau^{-1}(i+1)$. If both indices belong to
the same block they are consecutive and the only entry is
$\partial_{ab}$ in row $\tau$. Otherwise the rows $\tau$ and
$s_i\tau$ both have the entry $(c_a-c_b)^{-1}$. This proves
the stated target. Previously allowed mixed poles stay mixed
under further splits. The shuffle basis for a refinement consists
of a first shuffle times the shuffles inside its blocks, uniquely.
Thus the two iterated maps agree. An empty block changes nothing.

The dilation fixes permutations and acts by
\[
 c_i\longmapsto c_i/n,\qquad U_i\longmapsto U_i^n,\qquad
 \partial_{ij}\longmapsto n\partial_{ij}.
\]
The pole in~\eqref{rep:cm-poles} becomes $n/(c_i-c_j+nmh)$.
Conjugation therefore commutes with projection and with all
shuffle matrices. For $|n|>1$ this is an embedding of the
translation algebra. Its inverse on the full space of functions
would allow fractional shifts.
\end{proof}

\paragraph{Adjoining the dilations.}
One can include the dilations in the coproduct itself. Take the
skew semigroup algebra with finite sums $\sum_{n\ne0}P_n D_n$
over the nonzero integers under multiplication, with
$D_n P=\delta_n(P)D_n$, $D_1=1$ and $D_nD_m=D_{nm}$.
Here we take only the indicated integral dilations, without
requiring their inverses in this algebra. Then
\begin{equation}\label{rep:cm-group}
 \Delta^c_\pi D_n
   =\operatorname{Id}_{r_\pi}\left(\bigotimes_{A\in\pi} D_n^{A}\right).
\end{equation}
The superscript means scaling the variables of $A$. In the
localized target one adjoins these simultaneous dilations to the
block algebra. Formula~\eqref{rep:cm-dilate} is exactly the
required cross relation. The distinct semigroup degrees preserve
faithfulness and the group-like formula preserves refinement.
This extension also acts faithfully on polynomials. In a finite
sum the substitutions are affine maps with linear parts
$\sigma/n$ and translations determined by the shift vectors.
Distinct such maps give distinct points at a generic argument,
so interpolation separates their coefficients.

This enlargement matters even for the spherical problem. At
$\omega=0$ dilating the first Hamiltonian for two particles gives
\[
   (1+ng/u)U_1^n+(1-ng/u)U_2^n .
\]
For $n>1$ the first coefficient at $u=-g$ equals $1-n$.
For $n<-1$ the second one there equals $1+n$. Both violate
\eqref{rep:wall-zero}. Thus for $|n|>1$ the dilation cannot
be an endomorphism of the fixed spherical particle image even
modulo $\omega$.

\subsubsection{The factors across a cut}
For a common integer $n$ form the ordered product
\begin{equation}\label{rep:cm-cross}
 P_{A,B}^{[n]}=
       \prod_{a\in A}^{\longrightarrow}
       \prod_{b\in B}^{\longleftarrow} R_{ab}^{[n]} .
\end{equation}
The outer indices increase from left to right and the inner
ones decrease. Put $U_A=\prod_{a\in A}U_a$.
\begin{proposition}\label{rep:cm-prefix}
For successive blocks $A,B,C$ the products satisfy
\begin{equation}\label{rep:cm-cross-coc}
 P_{A,B}^{[n]}P_{A\cup B,C}^{[n]}
   =P_{B,C}^{[n]}P_{A,B\cup C}^{[n]} .
\end{equation}
For the split $A|B$ of the full list,
\begin{equation}\label{rep:cm-partial}
 \prod_{a\in A} A_a[n]=U_A^nP_{A,B}^{[n]},\qquad
 \prod_{b\in B} A_b[n]=(P_{A,B}^{[n]})^{-1}U_B^n.
\end{equation}
In particular, writing the full list as $D|\{i\}|F$ gives
\[
 A_i[n]=(P_{D,\{i\}\cup F}^{[n]})^{-1}
                   U_i^n P_{D\cup\{i\},F}^{[n]} .
\]
\end{proposition}
\begin{proof}
Suppress the common index. Writing $S_i^{[n]}=s_i R_{i,i+1}$
in the braid relation and moving the permutations to the left
gives $R_{ab}R_{ac}R_{bc}=R_{bc}R_{ac}R_{ab}$ for three letters.
Disjoint pairs commute. Thus
$P_{A\cup B,C}=P_{A,C}P_{B,C}$ and
$P_{A,B\cup C}=P_{A,C}P_{A,B}$. The three-letter identity
extends to three blocks by induction. For example, on splitting
$A=A_1\cup A_2$, commute $P_{A_2,B}$ past $P_{A_1,C}$,
apply the identity first to $A_2,B,C$ and then to $A_1,B,C$,
and commute the disjoint pairs back. Splitting $B$ or $C$ uses
the same argument with the indicated reversed order in the
second slot. This proves~\eqref{rep:cm-cross-coc}.

At fixed $n$ the modes commute by~\eqref{rep:46-word}. Write
$A=D\cup\{i\}$ with $i$ last. Then
$A_i[n]=P_{D,i}^{-1}U_i^nP_{i,B}$ by~\eqref{rep:46-mode}.
By induction the product for $A$ is
\[
 P_{D,i}^{-1} U_i^n P_{i,B}\, U_D^n P_{D,i\cup B}
   =U_A^n P_{D,i}^{-1}P_{i,B}P_{D,i\cup B}
   =U_A^n P_{A,B}.
\]
The total shift of $A$ commutes with its internal reflections.
Taking the cut with empty second block gives the total product,
hence also the second equality in~\eqref{rep:cm-partial}.
Dividing consecutive prefix products gives the single mode.
\end{proof}

The block product for $n\ne0$ is $\delta_n P_{A,B}^{[1]}$.
Different rows of the theta current can have different indices.
For those rows one applies the algebra homomorphism
\eqref{rep:cm-particle} to the factors in their original order.
For example, the difference
\[
 R_{12}^{[a]}R_{13}^{[b]}R_{23}^{[d]}
             -R_{23}^{[d]}R_{13}^{[b]}R_{12}^{[a]}
\]
takes $c_1^2,c_2^2,c_3^2$ respectively to
$g^2 d(b-a),g^2 b(a-d),g^2 a(d-b)$ by two divided differences.
The third divided difference vanishes on quadratics. Thus the
common-index identity cannot be applied to arbitrary mixed modes.

%% file: sections/oval-5-trigonometric-rs.tex
\section[Trigonometric Ruijsenaars]{Multiplicative difference opers and trigonometric Ruijsenaars}
\label{sec:oval5}
\subsection{Macdonald operators, XXZ and the cotangent flag variety}
The trigonometric Ruijsenaars Hamiltonians belong to the relativistic
particle family of Ruijsenaars and Schneider \cite{HistRS,QEllRuij}.
Their type-$A$ quantum difference operators, in a polynomial
normalization, have the Macdonald polynomials as joint eigenfunctions
\cite{QLowMac}. This gave the trigonometric particle spectrum a
description by symmetric functions. The quantum spin system has an
independent history. Yang and Yang's treatment of the anisotropic
Heisenberg chain in 1966 used Bethe roots to characterize its ground state
\cite{HistYY}. Inhomogeneities and a diagonal twist supply the two
sets of spectral parameters that occur in the XXZ problem below.

In the full-flag example three-dimensional mirror symmetry
exchanges these two sets of parameters \cite{IntroGK}. Our work on
the quantum $K$-theory of quiver varieties identifies quantum
tautological classes on $T^*\mathrm{Fl}$ with functions of the Bethe
roots, and gives a presentation by a classical trigonometric
Ruijsenaars level \cite{IntroKPSZ}. On quantizing the particle
momenta one gets difference equations for vertex functions
\cite{IntroQKZ}. The intervening classical level can be read off
from a single determinant of polynomial $q$-oper sections
\cite{IntroKSZ,Zoo}.

\par\smallskip\noindent\textbf{Summary of the results.}
On the simple Bethe spectrum in localized equivariant quantum
$K$-theory of $T^*\mathrm{Fl}(\mathbb C^N)$, the monic principal
Wronskians are the eigenvalue polynomials of the quantum tautological classes.
Theorem~\ref{thm:oval-five-tautological} gives their factorization
in the Bethe coordinates of \cite{IntroKPSZ}. We match these polynomials
to the normalized oper minors of \cite{IntroKSZ,Zoo}.
On the regular full-flag chart their
roots are the nested Bethe roots of the $N$-site fundamental XXZ chain
with one copy of each color. In the magnetic frame the twists are the
particle positions. Ratios of consecutive constant terms give the
momenta, and the top Wronskian prescribes the trigonometric
Ruijsenaars spectrum at the sites (Proposition~\ref{prop:oval-five-particle}).
Under the simple-root and nonresonance hypotheses of
Proposition~\ref{prop:oval-five-mixed-inverse}, the Bethe equations
uniquely determine each adjacent mixed minor from the principal ones.
For the quantized particles the normalized $K$-theory vertex gives a
joint chamber wave. At a regular partition specialization the
terminating flag gives the Macdonald polynomial $P_\lambda$, up to a
common character (Section~\ref{sec:quantum-5}).

At $p=\omega=0$ both elliptic Ruijsenaars limits give the ordinary
spherical DAHA action of Section~\ref{low:5}. In its faithful
Laurent representation the elementary symmetric functions of the
Cherednik operators restrict to the trigonometric Ruijsenaars
Hamiltonians~\eqref{low:macrest}. In the ordered eigenspace with
the prescribed symmetric character, the finite Hecke projector
selects the same Macdonald line as the terminating vertex.
The two families of symmetric functions in positions and in
Cherednik operators exchange roles under Macdonald evaluation
symmetry.

\label{sec:lower-five}

\subsection{Flags, weights, and the choice of normalization}
Let $Tz=qz$ on the spectral curve $\mathbb C^\times$, with $q$ of
infinite order. We use the polynomial chart of its compactification
to $\mathbb P^1$, with prescribed behavior at $0$ and $\infty$
\cite{IntroKSZ,Zoo}. Write $N$ for the rank and $1\leq i<N$ for a
simple-root color. We use the inverse transport convention of
Section~\ref{sec:flag-oper-conventions}.

\begin{definition}\label{def:oval-five-oper}
A multiplicative difference oper consists of a rank-$N$ bundle $V$,
a generically invertible meromorphic map $A:T^*V\dashrightarrow V$,
and a complete flag $0=V_0\subset V_1\subset\cdots\subset V_N=V$.
On the regular open set $A(T^*V_i)\subset V_{i+1}$ and the induced
line maps
\[
 \beta_i:T^*(V_i/V_{i-1})\longrightarrow V_{i+1}/V_i
\]
are isomorphisms. On the polynomial chart the regular singularity
data are the effective zero divisors of the extended graded maps in
the prescribed lattices. We represent these divisors by monic
polynomials $\Lambda_i$ on $\mathbb C^\times$. A simple site of
color $i$ is a simple zero of $\beta_i$.
\end{definition}

\begin{definition}\label{def:oval-five-miura}
A Miura oper has a second complete flag $F_\bullet$ satisfying
$A(T^*F_j)=F_j$ at the generic point. A regular semisimple
$Z$-twist is a meromorphic identification of the transport with
$Z=\operatorname{diag}(\xi_1,\ldots,\xi_N)$, where the $\xi_a$ are
distinct and nonzero. In an arbitrary frame it gives
$A(z)=g(z)Zg(qz)^{-1}$. We order the eigenlines so that $F_{N-i}$
in the split frame is the kernel of projection to the first $i$
coordinates. Isomorphisms intertwine the transport and preserve the
two flags. In determinant one we fix a trivialization of $\det V$
and impose $\prod_a\xi_a=1$.
\end{definition}

In the split frame the first oper line is locally generated by
$s=(s_a)$. The saturation of the span of
$s,Zs(Tz),\ldots,Z^{k-1}s(T^{k-1}z)$ is $V_k$ wherever the top
Wronskian is generically nonzero. Indeed, transversality identifies
the new column at each step with a generator of the next quotient
over the function field. A change of generator multiplies each column
by the corresponding translate of a scalar and preserves its span.
It is the projection of these columns along $F_{N-i}$ that will
produce the spin-chain roots.

For an ordered increasing index set $I$ of size $k$ let
\[
 M_I(z)_{aj}=\xi_a^j s_a(T^jz),\quad
 V_I(x)_{aj}=x_a^j,\quad \Delta_I(x)=\det V_I(x),
 \qquad a\in I,\quad 0\leq j<k .
\]
Put $d_I=\det M_I/\Delta_I(\xi)$. Write $A_i=d_{1,\dots,i}$,
$C_i=d_{1,\dots,i-1,i+1}$, and $A_0=1$.
These are coordinates of the flag relative to the ordered Miura flag.
The mixed minor $C_i$ changes exactly one eigendirection. The same
definitions apply on the additive difference oval with $Tz=z+\epsilon$.
\begin{proposition}\label{prop:oval-five-adjacent}
For the diagonally twisted cyclic columns with pairwise distinct
twists and either shift, the normalized adjacent minors satisfy
\begin{equation}
 \xi_{i+1} A_i(z) C_i(Tz)-\xi_i A_i(Tz) C_i(z)
 = (\xi_{i+1}-\xi_i) A_{i+1}(z) A_{i-1}(Tz).
 \label{eq:lower-dd}
\end{equation}
\end{proposition}
\begin{proof}
First use the raw determinants. The two
overlapping minors in the shifted columns acquire the factors
$\prod_{a\in I}\xi_a$. In the cross products their common factors cancel
except for $\xi_i$ and $\xi_{i+1}$. Desnanot-Jacobi now supplies
the product of the outer and common minors. Dividing by the two
Vandermonde determinants gives $\Delta_{1,\ldots,i+1}
\Delta_{1,\ldots,i-1}/(\Delta_{1,\ldots,i}
\Delta_{1,\ldots,i-1,i+1})=\xi_{i+1}-\xi_i$.
\end{proof}

Here is the precise role of regular singularities. With nested site
polynomials $\Lambda_i$, choose polynomial common factors $F_i$ in
the adapted frame so that
\[
 F_0=F_1=1,\qquad
 F_i(z)=\prod_{j<i}\prod_{h=0}^{i-j-1}\Lambda_j(T^hz),\qquad
 \frac{F_{i+1}(z)F_{i-1}(Tz)}{F_i(z)F_i(Tz)}=\Lambda_i(z).
\]
An overall scalar of a site polynomial is a framing choice. In a
regular singular oper these factors divide the $i$-minors; the residual
zeros of $Q_i=A_i/F_i$ describe intersections with the other flag.
Set $U_i=C_i/F_i$. With $Q_0=Q_N=1$ after a choice of the scalar of
the top wedge, the adjacent equations read
\begin{equation}
 \xi_{i+1}Q_i(z)U_i(Tz)-\xi_i Q_i(Tz)U_i(z)
 = (\xi_{i+1}-\xi_i)\Lambda_i(z)Q_{i-1}(Tz)Q_{i+1}(z).
 \label{eq:lower-QQ}
\end{equation}
The difference convention here places the forward shift on the mixed
minor in the first term. Forming the raw determinant with rows 1 and 2
recovers $\xi_2s_1(z)s_2(Tz)-\xi_1s_1(Tz)s_2(z)$.
This fixes which adjacent color in the Bethe equation carries the shift.
Reversing Dynkin and Miura orders changes that expression.

Write $R_i(z)=\Lambda_i(z)Q_{i-1}(Tz)Q_{i+1}(z)$.
At a simple zero $u$ of $Q_i$, evaluation of \eqref{eq:lower-QQ}
at $u$ and $T^{-1}u$ gives
\begin{equation}
 \frac{R_i(u)}{R_i(T^{-1}u)}
 =-\frac{\xi_i}{\xi_{i+1}}\frac{Q_i(Tu)}{Q_i(T^{-1}u)} .
 \label{eq:lower-root}
\end{equation}
All indicated ratios are on the admissible locus. In particular adjacent
roots, their required translates and the appropriate site endpoints
are disjoint, and all roots under consideration are simple. For the
multiplicative shift the moving roots are in $\mathbb C^*$, and the
twist ratios avoid $q^{\mathbb Z}$ when used in a global inverse.
Equation~\eqref{eq:lower-root} is the XXZ root equation in these frames.
For comparison with the usual product over other roots, let
$Q_i^{(u)}(z)=Q_i(z)/(z-u)$. Then the two difference models have
the explicit nested equation
\[
 \frac{\Lambda_i(u)}{\Lambda_i(T^{-1}u)}
 \frac{Q_{i-1}(Tu)}{Q_{i-1}(u)}
 \frac{Q_{i+1}(u)}{Q_{i+1}(T^{-1}u)}
 =\kappa_T\frac{\xi_i}{\xi_{i+1}}
 \frac{Q_i^{(u)}(Tu)}{Q_i^{(u)}(T^{-1}u)},\qquad
 \kappa_{qz}=q,\quad\kappa_{z+\epsilon}=1 .
\]
The numerical factor is the removed same-color root evaluated at its
two translates. At $i=1,N-1$ the missing neighbor contributes one.

The reduction to roots admits an elementary inverse for each mixed
minor. This gives a way to test exactly which polynomial has been
reconstructed at that step.

\begin{proposition}\label{prop:oval-five-mixed-inverse}
Let $Tz=qz$ and fix polynomials $Q_i,R_i$ as above. Assume that
the roots of $Q_i$ are simple and nonzero, that $Q_i(z)$ and
$Q_i(qz)$ are coprime, and that $R_i$ is nonzero at both points
$u,q^{-1}u$ for each root $u$. Suppose $\xi_i/\xi_{i+1}\notin q^{\mathbb Z}$.
There exists a polynomial $U_i$ solving \eqref{eq:lower-QQ} if and
only if the roots satisfy \eqref{eq:lower-root}. This $U_i$ is unique.
\end{proposition}
\begin{proof}
Necessity follows by evaluating \eqref{eq:lower-QQ} at the two points.
For sufficiency divide it by $Q_i(z)Q_i(qz)$ and put $f=U_i/Q_i$.
Prescribe the simple principal part of $f$ at each $u$ by matching
the term $-\xi_i f(z)$ there. At $q^{-1}u$ its translate has residue
$q^{-1}\xi_{i+1}\operatorname{res}_u f$.
The required residue agrees precisely by \eqref{eq:lower-root}.
Subtracting these principal parts leaves a polynomial on the right
of the difference equation. On the monomial $z^m$ the difference
operator acts by $\xi_{i+1}q^m-\xi_i$, which is nonzero. Solving for
this polynomial part gives $f$ with at most the prescribed simple
poles, hence $U_i=Q_i f$ is polynomial. For a homogeneous solution
the residue at each $u$ first vanishes and then every polynomial
coefficient vanishes.
\end{proof}
Appropriate degree conditions at infinity are part of the specified
sector. The full simultaneous
canonical Miura reconstruction is the localized type-$A$ result of
\cite[\S2]{Zoo}; producing one mixed minor proves only its adjacent step.

\subsection{The canonical site polynomial and the classical pencil}
In the canonical sector of \cite[Definition 2.9]{Zoo}, the indicated
$k$th minors have reduced degree $k$. The top wedge has simple
distinct sites and there are no prescribed interior singularities.
The following presentation exhibits the particle momenta in this
sector.

\begin{proposition}\label{prop:oval-five-particle}
Fix the ordered regular semisimple twist and a monic site polynomial
$\Lambda(z)=\prod_{l=1}^N(z-a_l)$ with simple nonzero roots.
On the cyclic chart where all components have degree one, rescale
the rows to $s_a=z-p_a$. Let $P=\operatorname{diag}(p_a)$,
$V=V_{1,\dots,N}(\xi)$ and $V_q=V_{1,\dots,N}(q\xi)$.
Then imposing the top site polynomial is equivalent to the classical
trigonometric RS level
\[
  \det(zI-L_5)=\Lambda(z),\qquad
  (L_5)_{ij}=p_i\ell_j^\xi(q^{-1}\xi_i),\qquad
  \ell_j^\xi(y)=\prod_{l\ne j}\frac{y-\xi_l}{\xi_j-\xi_l}.
\]
On the locus of full proper flag ranks and separated roots, the
ordered tuple of momenta and the monic cyclic components determine
one another.
\end{proposition}
\begin{proof}
The entire top matrix is
\[
 M(z)=z V_q-PV,\qquad
 \frac{\det M(z)}{\det V_q}=\det(zI-L_5),\qquad L_5=PV V_q^{-1}.
\]
The columns of $V_q^{-1}$ are the coefficients of the cardinal
polynomials at $q\xi_j$. Evaluating them at $\xi_i$ gives the
displayed entries. Conversely each tuple on the indicated open
level gives the cyclic sections $z-p_a$, and reading their zeros
recovers the tuple.
\end{proof}
This is the interpolation gauge of trigonometric RS.
The top sites specify every elementary spectral coefficient, including
$\det L_5=q^{-N(N-1)/2}\prod_i p_i$. Fixing the center fixes the
corresponding determinant coefficient.

The familiar many-body Hamiltonians can be read without expanding
the Wronskian. Write $x_i=\xi_i$, $y_i=x_i/q$ and
$B_x(t)=\prod_l(t-x_l)$. The matrix $L=L_5$ satisfies
\[
 (XL-qLX)_{ij}=q p_i B_x(y_i)/B_x'(x_j),\qquad
 X=\operatorname{diag}(x_i).
\]
This is a rank-one relation at generic parameters. More generally for
$L_{ij}=p_i\ell_j^x(y_i)$ its principal minors are
\begin{equation}
 \det L_{I,I}=\prod_{i\in I}p_i\,
 \frac{\Delta_I(y)}{\Delta_I(x)}
 \prod_{i\in I,\,k\notin I}\frac{y_i-x_k}{x_i-x_k}.
 \label{eq:lower-principal-H}
\end{equation}
Factor the omitted-node products out of the rows and columns. The
remaining evaluation matrix on $I$ is $V_I(y)V_I(x)^{-1}$.
Summing over $|I|=m$ gives the $m$th elementary spectral Hamiltonian.
For trigonometric RS the Vandermonde ratio is $q^{-m(m-1)/2}$.

It is important to keep the leading scalar of each minor. For monic
linear components normalize the $k$th minor by $\Delta_I(q\xi)$
instead of $\Delta_I(\xi)$. It is then monic and of degree $k$.
Take $F_i=1$ for $i<N$, take $F_N=\Lambda$, and put $Q_N=1$ after
dividing the monic top minor by $\Lambda$. In the resulting version
of \eqref{eq:lower-QQ}, the right hand side is multiplied by $q$:
indeed $\binom{i+1}2+\binom{i-1}2-2\binom i2=1$. This scalar cancels
from \eqref{eq:lower-root}. Using the unscaled Vandermonde gives exactly
\eqref{eq:lower-dd} and the top wedge $q^{N(N-1)/2}\Lambda$.
In this simple-site convention only the last color has a source, of
degree $N$; the internal $Q_i$ have degrees $i$. These degree conditions
describe this canonical chain sector, not arbitrary site weights.

One can even read the momenta using only the principal minors.
Each newly added
affine row enters its leading principal minor linearly in $p_i$.
The coefficient of $p_i z^{i-1}$ in the raw determinant is
$-\Delta(q\xi_1,\ldots,q\xi_{i-1},\xi_i)$, nonzero on the
nonresonant chart. Thus the first subleading coefficients of the
successive principal minors also recover all the $p_i$ recursively.
The top coefficient enters the last step via the prescribed $\Lambda$.
This gives uniqueness in the triangular reconstruction and a practical
test of candidate root data. To establish existence from arbitrary
admissible roots of the correct degrees one uses the full oper-Bethe
correspondence in \cite{Zoo}.

\par\smallskip\noindent\textbf{Two particles.}
Put $\Delta=\xi_2-\xi_1$. The normalized characteristic is
\[
 \Lambda(z)=
 \frac{\xi_2(z-p_1)(qz-p_2)-\xi_1(qz-p_1)(z-p_2)}{q\Delta}.
\]
The root $u=p_1$ of the principal minor satisfies
$\Lambda(u)/\Lambda(q^{-1}u)=q\xi_1/\xi_2$ at regular parameters.
In this frame the self-factor from $(qu-u)/(q^{-1}u-u)$ is $-q$.
The two classical level equations are the sum and product of the
prescribed site roots read from the same quadratic. This example fixes
both the ratio of twists and the monic prefactor.

\subsection{The differential and additive limits to ovals 7 and 8}
\label{sec:limit-5-7}
In the canonical chart write $\ell_j^x(v)=
\prod_{k\ne j}(v-x_k)/(x_j-x_k)$ for the cardinal polynomial at
the distinct nodes $x_i$. For $5\to7$ set $\xi_i=1+bc_i$ and
$q=1+bh_7$, with distinct $c_i$ and with $z,p_i,h_7$ fixed. The
normalized first difference in row $i$ tends to
\[
 b^{-1}\big[\xi_i f(qz)-f(z)\big]\longrightarrow
     (c_i+h_7z\partial_z)f(z).
\]
Successive divided differences give the higher twisted jets. In the
same coordinates
$(L_5)_{ij}=p_i\ell_j^\xi(\xi_i/q)
=p_i\ell_j^c((c_i-h_7)/(1+bh_7))$,
whose limit is precisely the rRS matrix at oval~7.

For \phantomsection\label{sec:limit-5-8}$5\to8$ hold $\xi_i$ fixed and write $q=1+a\epsilon$,
$z=1+au$, $p_i=1+aB_i$. Then a shift sends $u$ to
$u+\epsilon+a\epsilon u$. Dividing each affine cyclic component by
$a$ gives $u-B_i$ and hence the Wronskian with additive step as $a\to0$.
On the particle side expanding the same cardinal polynomials gives
\[
 \lim_{a\to0}(L_5-I)_{ij}/a
     =B_i\delta_{ij}-\epsilon\xi_i(\ell_j^\xi)'(\xi_i)
     =(L_8)_{ij}.
\]
The characteristic polynomial in the scaled variable is
$a^{-N}\det((1+au)I-L_5)$, which tends to $\det(uI-L_8)$.
These operations on all proper minors specialize the flags on the
chart of full proper ranks and the root equations at separated roots.

\subsection{Quantum multiplication on the cotangent bundle to the flag variety}
\label{sec:quantum-k-payoff}
Let $X=T^*\operatorname{Fl}(\mathbb C^N)$ and let $V_i$ denote the rank-$i$ tautological subbundle on $X$, with $V_0=0$ and $V_N=\mathbb C^N$. The diagonal torus acts on the framing $V_N$ with characters $a_1,\dots,a_N$. Write $q$ for the parameter denoted $\hbar$ in \cite{IntroKPSZ}, and $z_i=\xi_i/\xi_{i+1}$ for the K\"ahler parameter of the $i$th simple curve. The shift of the source curve used to define quasimap vertex functions is a separate parameter. Work in localized equivariant quantum $K$-theory, completed initially in the $z_i$ at the large-radius chamber. The ordered torus-fixed flags correspond to permutations of the $N$ coordinate lines. There are $N!$ of them. On the spin-chain side the complete flag selects the weight space in which each of the $N$ colors occurs once.

For a class of the form $\Lambda^j V_i$, let $M_{i,j}$ be quantum multiplication by its quantum tautological deformation. The hat in $\widehat{\Lambda^jV_i}$ denotes this deformation defined by quasimap counts. The Bethe algebra acts through a commuting family of operators, which we package in the monic polynomial
\[
 \mathbf B_i(v)=\sum_{j=0}^{i}(-1)^j v^{i-j}M_{i,j},\qquad M_{i,0}=I .
\]
\begin{theorem}\label{thm:oval-five-tautological}
In localized equivariant quantum $K$-theory of the cotangent full
flag variety, let $\ell$ be a common Bethe eigenline on the simple
spectrum locus. If $s_{i,\alpha}$ are its roots in the equivariant
normalization, then
\[
  \mathbf B_i(v)|_\ell=B_i(v)\,\mathrm{id}_\ell,\qquad
  B_i(v)=\prod_{\alpha=1}^i(v-s_{i,\alpha}).
\]
\end{theorem}
\begin{proof}
By \cite[Theorem~3.4 and Proposition~3.5]{IntroKPSZ}, quantum
multiplication by the deformation of a tautological class acts on
$\ell$ by evaluation of its character on the Bethe roots. The
character of $\Lambda^j V_i$ is the $j$th elementary symmetric
polynomial. Substituting these characters in $\mathbf B_i$ gives the
factorization.
\end{proof}
In the centered spectral variable of that paper the operator is
$q^{i^2/2}\mathbf B_i(q^{-i/2}u)$, with zeros $q^{i/2}s_{i,\alpha}$.
Use $B_0=1$ and $B_N(v)=\prod_a(v-a_a)$.

These normalizations allow the tautological eigenvalues to be read directly from the oper. In the centered $i$-row determinant of \cite[Proposition~4.5]{IntroKPSZ}, column $j$, indexed from zero, evaluates the affine component at $q^{j-(i-1)/2}u$. Substitute $u=q^{i/2}v$ and write its component root as $q^{1/2}p_a$. After stripping $q^{1/2}$ from each row, the entries become $\xi_a^j(q^jv-p_a)$. Dividing by the leading coefficient gives exactly the monic principal minor $Q_i(v)$ of the present section. Hence $Q_i=B_i$. Evaluation at the constant term gives a particularly simple dictionary
\[
 Q_i(0)=(-1)^i q^{-\binom i2}\prod_{a=1}^{i}p_a ,
 \qquad
 p_i=-q^{i-1}\frac{B_i(0)}{B_{i-1}(0)} .
\]
Indeed the constant matrix has rows $-p_a(1,\xi_a,\ldots,\xi_a^{i-1})$, while its leading determinant is the Vandermonde at $q\xi_a$. Thus $q^{1-i}p_i$ is the ratio of the two consecutive quantum determinant-class eigenvalues. The top eigenvalue specifies $\det(vI-L_5)=\prod_a(v-a_a)$. In this magnetic frame the classical positions are the twists $\xi_i$ up to common scale. The electric presentation fixes positions at the framing characters and prescribes the twist spectrum, with reciprocal coupling in the reflected interpolation convention \cite[Theorems~4.9 and~4.10]{IntroKPSZ}. The momenta in the magnetic formula above belong to the first of these two presentations.

\paragraph{The tautological line on $T^*\mathbb P^1$.}
Here $V_1$ is a line, and its quantum multiplication eigenvalue $s$ is the single root of $B_1$. Write $z=\xi_1/\xi_2$. On the admissible multiplicative chart the rank-two Bethe relation, with $\Lambda(v)=(v-a_1)(v-a_2)$, gives
\[
 \frac{\Lambda(s)}{\Lambda(q^{-1}s)}=qz,\qquad
 (s-a_1)(s-a_2)=\frac{z}{q}(s-qa_1)(s-qa_2).
\]
The $q^{-1}$ multiplying $z$ in the second equation includes the two powers from evaluating a monic quadratic at $q^{-1}s$. At $z=0$ the two eigenvalues approach $a_1,a_2$, the torus characters of the tautological line at the two fixed points. For distinct $a_1,a_2$, both simple roots continue in $z$ near this chamber. The determinant-class formula yields $p_1=s$ and $p_2=q a_1a_2/s$. In these variables the characteristic-level equations are
\[
 \det L_5=q^{-1}p_1p_2=a_1a_2,\qquad
 \operatorname{tr}L_5=
 \frac{1-z/q}{1-z}p_1+\frac{q^{-1}-z}{1-z}p_2=a_1+a_2 .
\]
Substituting $p_2$ in the trace and clearing its denominator gives the displayed quadratic for $s$. Conversely each admissible root supplies both momenta and the entire two-particle characteristic polynomial. In this example the multiplication spectrum, the cyclic minor, and the fixed-position level can all be recovered from one quadratic with a specified equivariant and K\"ahler normalization. At distinct eigenvalues $s_+,s_-$ the two spectral idempotents of $M=M_{1,1}$ are
\[
 e_+=\frac{M-s_-I}{s_+-s_-},\qquad
 e_-=\frac{M-s_+I}{s_--s_+}.
\]
They have limits at $z=0$ given by the two localized fixed-point projectors. In particular the quadratic in $s$ is also an operator relation, with $I$ supplying the constant terms. On this regular locus the quantum multiplication algebra is generated by $M$, since a function on the two points has arbitrary values on the two idempotents. This recovers its two-dimensional algebra structure from the particle level and explains the significance of the branch discriminant as the place where this interpolation formula ceases to separate the states.

For coincident framing characters or a vanishing Bethe denominator, the completed quantum ring and the multiplicities of its spectrum require separate treatment from this calculation with simple eigenlines.

\subsection{Quantum trigonometric Ruijsenaars and flag vertex functions}
\label{sec:quantum-5}
Quantize the multiplicative particle positions $X_i=\xi_i$ by taking
$(T_i f)(X)=f(X_1,\ldots,q_{\rm s}X_i,\ldots,X_N)$.
The source-curve rotation $Q=q_{\rm s}$ gives the quantum step.
Write $H$ for the cotangent weight, denoted $\hbar$ in \cite{IntroKPSZ},
and $t$ for the coupling in the following Macdonald convention.
Write $T_I=\prod_{i\in I}T_i$. The commuting operators and
the joint eigenvalue problem are
\begin{equation}
 D_r=t^{\binom r2}\sum_{|I|=r}
 \prod_{i\in I,\,j\notin I}\frac{tX_i-X_j}{X_i-X_j}\,T_I,
 \qquad D_r\Psi=e_r(a_1,\ldots,a_N)\Psi ,
 \quad 1\le r\le N .
 \label{eq:qlow-macdonald}
\end{equation}
The $a_i$ here are the spectral parameters in monic Macdonald normalization.
The oper pencil above has coupling $q_{\rm oper}^{-1}$. Setting
$t=q_{\rm oper}^{-1}$ and replacing $T_i$ by commuting symbols $p_i$
gives its characteristic
coefficients, including the factor $t^{\binom r2}$. For the centered
Hamiltonians in Section~\ref{sec:quantum-dictionary} both sides of
\eqref{eq:qlow-macdonald} acquire the factor $t^{-r(N-1)/2}$.
This also specifies the normalization of the last conserved quantity,
$D_N=t^{\binom N2}T_1\cdots T_N$.

The general connection with flag vertex functions is described in
\cite[\S2.5]{QLowADHM}. Let
$X=T^*\mathrm{Fl}(\mathbb C^N)$ and fix an ordering $w$ of the framing
weights, hence a torus fixed flag. The bare vertex with unit insertion
is the generating series of equivariant $K$-theoretic pushforwards
\[
 V_w(\mathbf z)=\sum_{\mathbf d\ge0}\mathbf z^{\mathbf d}
 i_w^*(\mathrm{ev}_\infty)_*
 \widehat{\mathcal O}_{\mathrm{vir},\mathbf d}.
\]
Here $i_w$ is the inclusion of the fixed flag. The pushforward is taken from degree-$\mathbf d$ quasimaps
nonsingular at the evaluation point, by equivariant localization.
The choice of effective Novikov variables and the ordering of framing
weights both enter the chamber identification with a Macdonald series.
The monic normalization in \eqref{eq:qlow-macdonald} is fixed by its
constant term $e_r(T_1,tT_2,\ldots,t^{N-1}T_N)$ as every
$X_i/X_{i+1}\to0$.
For the chosen spectral ordering $(b_1,\ldots,b_N)$ of the $a_i$, the
character $C_t$ therefore satisfies $T_i C_t=t^{1-i}b_i C_t$.
On logarithmic lifts one can take
$C_t=\prod_i X_i^{\log(t^{1-i}b_i)/\log q_{\rm s}}$.
An equivalent meromorphic normalization uses theta quotients having
the same shift ratios. Below we make the fixed-point and Novikov
identifications explicitly in rank two.
The equations \eqref{eq:qlow-macdonald} shift the K\"ahler
variables, and the companion equivariant difference equation gives
the electric polarization \cite{IntroReview,IntroQKZ,QLowADHM}.
The momenta in the localized quantum $K$-ring presentation
above act by commuting quantum tautological multiplication. Their
joint eigenvalues satisfy the classical characteristic equation
\cite{IntroKPSZ}. In a local semiclassical branch
$\Psi\sim\exp(S/\log q_{\rm s})$ the ratio $T_i\Psi/\Psi$ tends to
$\exp(\partial_{\log X_i}S)$. To express the equations in the reciprocal
classical coupling, the following scalar transformation also changes
the character and the resulting semiclassical momenta.

\begin{lemma}\label{lem:macdonald-coupling-reflection}
Let $t'=Q/t$ and write
$(u;Q)_\infty=\prod_{m\ge0}(1-Q^m u)$. In a chamber with regular
denominators define
\[
 S_t(X)=\prod_{i=1}^N X_i^{(i-1)\log(t/t')/\log Q}
 \prod_{i<j}\frac{(t'X_i/X_j;Q)_\infty}{(t X_i/X_j;Q)_\infty} .
\]
Then $D_r(t')S_t=S_tD_r(t)$ for every $r$. The products may be taken
analytically for $|Q|<1$ or as formal chamber series, with the characters
understood on logarithmic lifts.
\end{lemma}
\begin{proof}
Compare the coefficient of $T_I$ on the two sides. For a pair $i<j$
put $Z=X_i/X_j$. If $i\in I$ and $j\notin I$, the ratio contributed by
the infinite product in $T_I S_t/S_t$ is $(1-tZ)/(1-t'Z)$. This
changes the $t'$ factor of the Hamiltonian to the $t$ factor. If
$j\in I$ and $i\notin I$, the ratio is
$(1-t'Z/Q)/(1-tZ/Q)=(1-Z/t)/(1-Z/t')$. Together with a factor $t/t'$
from the monomial it again changes the $t'$ factor to the $t$ factor.
The monomial supplies one such factor for each $i<j$ with $j\in I$.
The factors from pairs with both indices in $I$ change the prefactor
$(t')^{\binom r2}$ to $t^{\binom r2}$. Pairs outside $I$ contribute one.
\end{proof}

For $N=2$, put $Z=X_1/X_2$. Let $A$ be the tautological character at
the fixed point and $B$ the other framing character. The corresponding
spectral ordering in this chamber is $(B,A)$. Write
$\Psi=C_t\sum_{d\ge0}c_d Z^d$, with $c_0=1$,
$T_1 C_t=B C_t$ and $T_2 C_t=(A/t)C_t$. Then $D_2\Psi=AB\Psi$.
Clearing $1-Z$ in $D_1\Psi=(A+B)\Psi$ gives the coefficient recurrence
\[
 \frac{c_d}{c_{d-1}}=\frac{Q}{t}
 \frac{(1-tQ^{d-1})(1-t(B/A)Q^{d-1})}
 {(1-Q^d)(1-(B/A)Q^d)},\qquad d\ge1 .
\]
With $(u;Q)_d=\prod_{m=0}^{d-1}(1-Q^m u)$, the unit localization series is
\begin{equation}
 V_A^H(Z)=\sum_{d\ge0}\left(\frac{QZ}{H}\right)^d
 \frac{(H;Q)_d(HB/A;Q)_d}{(Q;Q)_d(QB/A;Q)_d} .
 \label{eq:qlow-p1-vertex}
\end{equation}
Here $Z$ is the variable $\zeta_1/\zeta_2$ in
\cite[Corollary~2.8]{QLowADHM}. The displayed localization in
\cite[Proposition~3.2]{IntroKPSZ} contains an additional factor $Q^d$
for this variety, so its raw variable satisfies $Z=Qz_{\rm raw}$. Each
degree in \eqref{eq:qlow-p1-vertex} agrees with the recurrence at $t=H$.
Lemma~\ref{lem:macdonald-coupling-reflection} transforms $C_H V_A^H$ into
a solution with $t=Q/H$ and character $C_{Q/H}$. Equivalently, uniqueness
of the normalized recurrence at regular parameters gives the $q$-Euler
identity
\[
 V_A^H(Z)=\frac{(HZ;Q)_\infty}{((Q/H)Z;Q)_\infty}\,V_A^{Q/H}(Z) .
\]
Thus the coupling of the reflected difference operator tends to
$H^{-1}=q_{\rm oper}^{-1}$ as $Q\to 1$.

\subsubsection{The terminating fixed flag}
Write $Z_i=X_i/X_{i+1}$ and let $K$ be the localized equivariant coefficient field.
At a fixed flag $w$ the bare unit vertex belongs to
$1+(Z_1,\ldots,Z_{N-1})K[[Z_1,\ldots,Z_{N-1}]]$.
In the $t=H$ convention write
$C_w=C_t$ for the character with $T_i C_w=t^{1-i}b_i C_w$.
The flag vertex theorem \cite[Thm.~2.10, Prop.~2.11]{QLowADHM} gives
\[
 \Psi_w=C_wV_w,\qquad
 D_r\Psi_w=e_r(b)\Psi_w,\qquad
 \sum_{r=0}^N(-u)^re_r(b)=\prod_{i=1}^N(1-ub_i).
\]
It is the fixed-flag component of the full vertex series that solves
these equations. Extracting one Novikov coefficient does not in
general preserve them. The ordering of $b$ selects the chamber wave
even though the unordered tuple determines its eigenvalues
\cite{NoumiShiraishi}.

Let $\lambda_1\ge\cdots\ge\lambda_N\ge0$ and specialize the
unordered framing weights to
$\{a_i\}=\{A\,t^{N-i}Q^{\lambda_i}:1\le i\le N\}$. In this chamber
the flag with
\[
 b_i=A\,t^{i-1}Q^{\lambda_{N+1-i}}
\]
has a terminating vertex at regular parameters. Indeed for $A=1$
its leading character is $C_w=\prod_i X_i^{\lambda_{N+1-i}}$.
The monic Macdonald polynomial $P_\lambda(X;Q,t)$ has this leading
monomial in the $Z_i$ chamber and solves the same joint equations.
Uniqueness of the normalized chamber solution gives
$V_w=P_\lambda/C_w$, a polynomial in the $Z_i$
\cite[Ch.~VI]{MacdonaldBook}. Other flags generally retain infinite
series. For arbitrary $A$, tensor this wave by a common character
$T_i C_A=A C_A$. The $r$th energy acquires the factor $A^r$.
A determinant twist covers dominant signatures with negative last part.
The framing lattice written with $\hbar^{i-N}$ in
\cite[(2.18)--(2.20)]{QLowADHM} is expressed here by the monic tuple
$t^{N-i}Q^{\lambda_i}$. Lemma~\ref{lem:macdonald-coupling-reflection}
gives the separate change of wave when reflecting the cotangent coupling.

For $T^*\mathbb P^1$ put $m=\lambda_1-\lambda_2$ and denote the
tautological framing in \eqref{eq:qlow-p1-vertex} by $A_{\rm fp}$.
Now $B/A_{\rm fp}=t^{-1}Q^{-m}$, and the two numerator factors are
$(t;Q)_d(Q^{-m};Q)_d$. The second vanishes for $d>m$.
Assuming regular denominators and taking the common framing scale
to be one, the leading monomial is $X_1^{\lambda_2}X_2^{\lambda_1}$.
For instance,
\[
 P_{(2,0)}
 =X_1^2+X_2^2+\frac{(1+Q)(1-t)}{1-Qt}X_1X_2,\qquad
 (E_1,E_2)=(1+tQ^2,tQ^2).
\]
This example fixes the ordering used in the $3\to5$ limit as well as
the scalar prefactor in $D_2$.

A second finite expansion occurs at $t=Q^{-m}$, $m\ge0$, with
generic spectral character. Quasi-invariance gives a trigonometric
Baker-Akhiezer wave equal to a character times a finite Laurent
sum, generally without Weyl symmetry \cite{ChalykhMac}. Here it is
the coupling that is specialized. At a root of unity the chamber
recurrence can be singular. The full-cycle identity
\eqref{eq:overview-adams} is an operator specialization there.

\input{sections/rep-lower-5}

%% file: sections/rep-lower-5.tex
\subsection{The double affine Hecke algebra and the spherical module}
\label{low:5}
A quantum shift in one particle generally breaks permutation symmetry.
Cherednik's construction retains the ordered particle labels until
the last step. One first constructs $N$ commuting operators on all
Laurent polynomials. Their symmetric combinations preserve the
symmetric polynomials and recover the Ruijsenaars Hamiltonians
\cite{LowCheKZ,LowCheMac,LowKir,LowCheBook}. This order of operations
will also be important at the three lower ovals.

\subsubsection{Two particles and the two deformation parameters}
Use the quantum shift $Q$ and the coupling $t$ of
\eqref{eq:qlow-macdonald}, initially independent and generic.
Write $s_i$ for the transposition of $X_i,X_{i+1}$ and reserve
$T_i$ for the bare $Q$-shift. For $N=2$ put
\[
 A=\frac{tX_1-X_2}{X_1-X_2},\qquad
 \mathsf T=t+A(s_1-1),\qquad
 \Omega=s_1T_1 .
\]
The difference $s_1f-f$ is divisible by $X_1-X_2$.
Moreover $A+s_1(A)=t+1$, which gives
$(\mathsf T-t)(\mathsf T+1)=0$. Define
\[
 Y_1=\mathsf T\Omega,\qquad Y_2=t\Omega\mathsf T^{-1}.
\]
Since $\Omega^2=T_1T_2$ commutes with $\mathsf T$, both products
$Y_1Y_2,Y_2Y_1$ equal $tT_1T_2$. On a symmetric $f$,
\[
 Y_1 f=A T_1 f+(t-A)T_2 f,\qquad Y_2 f=T_2 f.
\]
The coefficient of $T_2 f$ in the sum is $t+1-A$.
Thus the two elementary symmetric functions of $Y$ give exactly
$D_1,D_2$, including the factor $t$ in the last integral.
The eigenspace of $\mathsf T$ with eigenvalue $t$ consists of
the symmetric polynomials in the Laurent ring. Its projector is
$(1+\mathsf T)/(1+t)$.

\subsubsection{The polynomial representation in arbitrary rank}
Work over $\mathbb C(Q,t)$ on the Laurent polynomial module
$\mathbb C(Q,t)[X_1^{\pm1},\ldots,X_N^{\pm1}]$. In the faithful
polynomial realization the $\mathrm{GL}(N)$ double affine Hecke
algebra is generated by the coordinate multiplications $X_i^{\pm1}$,
the operators $\mathsf T_i$ and $\Omega^{\pm1}$, where
\begin{align}
 \mathsf T_i&=t+\frac{tX_i-X_{i+1}}{X_i-X_{i+1}}(s_i-1),&
 (\Omega f)(X)&=f(QX_N,X_1,\ldots,X_{N-1}).
 \label{low:hecke}
\end{align}
The $\mathsf T_i$ satisfy the finite braid relations and the
quadratic relation above. In particular
$\mathsf T_i^{-1}=t^{-1}(\mathsf T_i+1-t)$.
The commuting Cherednik operators in monic normalization are
\begin{equation}
 Y_i=t^{i-1}\mathsf T_i\cdots\mathsf T_{N-1}
       \Omega\mathsf T_1^{-1}\cdots\mathsf T_{i-1}^{-1}.
 \label{low:Y}
\end{equation}
The two Bernstein relations read
$\mathsf T_i X_i\mathsf T_i=tX_{i+1}$ and
$\mathsf T_iY_{i+1}\mathsf T_i=tY_i$.
The total translation $\Omega^N$ multiplies every $X_i$ in the
argument by $Q$. Thus the two parameters have distinct roles in
the algebra even when the oper shift is expressed in terms of $t$.

\subsubsection{The rotation relation and the ordered basis}
For clarity we give the presentation in the position coordinates.
Adjoin $\mathsf T_0=\Omega\mathsf T_1\Omega^{-1}$, with subscripts
taken modulo $N$. Use the extended affine Hecke relations
\[
 (\mathsf T_i-t)(\mathsf T_i+1)=0,\qquad
 \Omega\mathsf T_i\Omega^{-1}=\mathsf T_{i-1}
\]
and the affine braid relations. In rank two there is no finite braid
between the two nodes. The $X_i$ commute and are invertible. The
remaining relations, for $1\le i<N$ and Laurent polynomials $f$, are
\begin{align}
 \mathsf T_i f(X)&=(s_i f)(X)\mathsf T_i+
 (t-1)X_{i+1}\frac{f(X)-(s_i f)(X)}{X_{i+1}-X_i},\notag\\
 \Omega X_1\Omega^{-1}&=QX_N,\qquad
 \Omega X_j\Omega^{-1}=X_{j-1}\quad (2\le j\le N).
 \label{low:5-cyclic}
\end{align}
The divided difference follows by subtracting the two reflection
terms in \eqref{low:hecke}. It suffices to impose it on the coordinates,
since it extends to products and inverses. Conjugation gives the rule
at node zero. In particular the full turn has infinite order for
generic $Q$.

\begin{proposition}[Bernstein basis in the particle normalization]
\label{low:5-pbw}
The ordered monomials
\[
 X^\alpha\mathsf T_wY^\beta,\qquad
 \alpha,\beta\in\mathbb Z^N,\quad w\in S_N ,
\]
form a basis over $\mathbb C(Q,t)$. The action on Laurent
polynomials is faithful.
\end{proposition}
\begin{proof}
The preceding relations move each Laurent coefficient to the left.
The affine Hecke algebra on $\Omega,\mathsf T_i$ has the Bernstein
basis $\mathsf T_wY^\beta$ by the affine presentation
\cite[Lecture~3]{LowKir}, \cite{LowCheBook}. Here one uses the
$\mathrm{GL}(N)$ translation lattice, retaining the diagonal
translation. This gives spanning.

For independence, clear a purported finite relation of all
denominators in $t$, remove the common power of $t-1$ and specialize
at $t=1$. The operators are regular there. The letters $Y_i$ become
the bare shifts $T_i$ by \eqref{low:Y}, while $\mathsf T_w$ becomes
the permutation $w$. The finitely many distinct shifted and permuted
evaluation points are different at a generic tuple $X$ because $Q$
has infinite order. Polynomial interpolation at these points
separates their coefficients. Varying $X$ forces each Laurent
polynomial coefficient to vanish identically, contradicting the
choice of the common power. This is the type-$A$ faithfulness
argument in our parameters, cf.~\cite[Corollary~5.8]{LowKir}.
\end{proof}

\subsubsection{Spherical restriction and the spectral characters}
For a reduced expression of $w\in S_N$ let $\mathsf T_w$ be the
corresponding product. With $\ell(w)$ the length, put
\[
 e_t=\frac{\sum_w\mathsf T_w}{\sum_w t^{\ell(w)}} .
\]
The relation $\mathsf T_i e_t=e_t\mathsf T_i=t e_t$ implies
$e_t^2=e_t$. The algebra $e_t H e_t$, with $H$ the double affine
Hecke algebra just described, acts on the image of $e_t$. This
is the spherical representation. The restriction formula of
Cherednik \cite{LowCheMac,LowCheBook}, \cite[Theorem~5.9]{LowKir}
for the minuscule weights, in our conventions is
\begin{equation}
 \left.\prod_{i=1}^N(1-vY_i)\right|_{\rm sym}
       =\sum_{r=0}^N(-v)^rD_r.
 \label{low:macrest}
\end{equation}
One way to check the normalization is to use
$t^{-1/2}\mathsf T_i$ in the two strings in \eqref{low:Y},
dropping $t^{i-1}$. This gives $t^{-(N-1)/2}Y_i$ and hence
the centered integral $t^{-r(N-1)/2}D_r$ in degree $r$.
In the monic convention $Y_i1=t^{N-i}$ and the product of
the $Y_i$ is $t^{\binom N2}\Omega^N$.

The spherical action is faithful as well. An element $e_t A e_t$
that kills all symmetric functions kills the full polynomial
module, since its rightmost factor first projects there. The
Hamiltonians $D_1,\ldots,D_N$ are algebraically independent. Indeed
their characters on the $P_\lambda$ are the elementary symmetric
functions of $t^{N-i}Q^{\lambda_i}$. These spectral tuples are
Zariski dense in the torus. One can vary each nonnegative gap
$\lambda_i-\lambda_{i+1}$ and the last part independently and
use that $Q$ has infinite order.

Before projection the simultaneous eigenbasis consists of the
nonsymmetric Macdonald polynomials indexed by integral compositions
$\mu$ \cite{LowCheNS}. In the order of \eqref{low:Y} the $i$th
eigenvalue is
\[
 Q^{\mu_i}t^{\,\#\{j:\mu_j<\mu_i\}
                   +\#\{j>i:\mu_j=\mu_i\}} .
\]
The tie convention gives $Y_i1=t^{N-i}$. The multiset of eigenvalues
is unchanged by sorting $\mu$, so the spherical character determines
its dominant signature $\lambda$. One can also pass between adjacent
spectral orders inside the algebra. Put
\[
 I_i=(Y_i-Y_{i+1})\mathsf T_i-(t-1)Y_i .
\]
The second Bernstein relation gives
$\mathsf T_iY_i=Y_{i+1}\mathsf T_i+(t-1)Y_i$ and
$\mathsf T_iY_{i+1}=Y_i\mathsf T_i-(t-1)Y_i$.
Consequently
\[
 I_i f(Y)=(s_i f)(Y)I_i,\qquad
 I_i^2=(Y_i-tY_{i+1})(Y_{i+1}-tY_i).
\]
The square follows by substituting the two identities and reducing
$\mathsf T_i^2$. In particular the inverse exchange requires exactly
the indicated factors to be units. This explains the two orientations
of the localized spectral divisor. Projection by $e_t$ selects the
one-dimensional symmetric line of $P_\lambda$ in this joint
symmetric character space.
Consequently the terminating flag in Section~\ref{sec:quantum-5}
selects a spherical line of this representation. For a generic
framing the vertex lies in a chamber completion with a prescribed
leading character. The joint equations of the spherical commuting
subalgebra make sense there even when the individual simple
reflections change chambers.

\subsubsection{What the polynomial module selects}
The cyclic vector $1$ has finite Hecke character
$\mathsf T_i\mapsto t$ and joint $Y$-character
$(t^{N-1},\ldots,1)$. The Laurent multiplications generate the
entire module from this vector. Thus we have specified an inducing
character as well as an algebra. Replacing the character leads to
the wider problem of induced and simple modules studied by
Vasserot \cite{LowVas}. In the geometric construction one uses
the equivariant $K$-theory of Steinberg varieties of affine type
\cite{LowVVFlag}. The affine flags in this construction encode
relative position in convolution. The finite flags in the vertex
calculation above specify the target of the quasimap. The distinction
matters when comparing either construction with the oper flag,
which belongs to a bundle on the spectral curve.

\subsubsection{One multiplication matrix and its additive limit}
The spectral character determines the diagonal action of $D_r$.
For the other commuting family we also need the coefficients of
multiplication. In degree two let $m_{(2)}=\sum_i X_i^2$ and
$m_{(1,1)}=\sum_{i<j}X_iX_j$. For $N\ge2$ the two possible
moves from the one-box partition give
\begin{equation}\label{low:5-moves}
 e_1(X)P_{(1)}=P_{(2)}+
       \frac{(1-Q)(1+t)}{1-Qt}P_{(1,1)}.
\end{equation}
Indeed the coefficient of $m_{(1,1)}$ in $D_1 m_{(2)}$ is
$t^{N-2}(Q^2-1)(t-1)$. For $N=2$ this follows from the two
coefficients of $T_1,T_2$ above. Setting $X_N=0$ in the
polynomial action of $D_1$ gives $tD_1$ in $N-1$ variables
plus the identity, proving the formula by induction.
The difference of the two diagonal entries is
$t^{N-2}(Q-1)(Qt-1)$. Thus $P_{(2)}$ has lower coefficient
$(1+Q)(1-t)/(1-Qt)$ and $P_{(1,1)}=m_{(1,1)}$.
This proves~\eqref{low:5-moves}. At $t=Q^k$ and $Q\to1$ the
second move has coefficient $2/(1+k)$, fixing the Jack
normalization at oval~8. At oval~2 the same two moves are
deformed by the theta ratio in Section~\ref{rep:guide}.

\subsubsection{Changing polarization and changing the particle number}
The two commuting subalgebras of symmetric Laurent polynomials
in $X$ and in $Y$ act by multiplication and by the operators
\eqref{low:macrest}, respectively. The difference Fourier transform
and Macdonald evaluation symmetry compare their spectral characters
\cite{MirrorCherednik}. For example, putting
$V_i(\lambda)=t^{N-i}Q^{\lambda_i}$ gives
\[
 \frac{P_\lambda(V(\mu))}{P_\lambda(V(0))}
 =\frac{P_\mu(V(\lambda))}{P_\mu(V(0))}.
\]
The denominator is the value at the trivial partition. This is
the specialization of the spectral pairing at the trigonometric
boundary of Sections~\ref{rep:2} and~\ref{rep:3}. The classical
multiplicative Calogero-Moser space also has an algebraic realization
through the center of the double affine Hecke algebra at quantum
step one \cite{IntroOblomkov}. Passing to that center differs from
the differential scaling $Q=e^\delta$, $t=e^{k\delta}$ of
Section~\ref{low:8}, in which both parameters approach one.

For varying $N$, Schiffmann and Vasserot construct surjective maps
from the elliptic Hall algebra to the finite spherical algebras and
identify the stable positive part using compatible specializations
\cite[Theorems~3.1 and~4.6]{AtlasSV}. Its current presentation and
its geometric action on the $K$-theory of Hilbert schemes are
described in \cite{RepS,RepSV}. Together with the quantum toroidal
description \cite{RepFJMM,AtlasTsy}, this accounts for the second
algebra at oval~5. At $p=\omega=0$ the current of
Theorem~\ref{thm:dell-hall-current} acts in this rank-$N$ quotient
by $\prod_{i=1}^N(1-zY_i)$ on symmetric Laurent polynomials.
Here $e_r(Y)=0$ for $r>N$, while $e_N(Y)$ gives the common shift
with the factor $t^{\binom N2}$.

%% file: sections/oval-6-elliptic-cm.tex
\section[Elliptic Calogero-Moser]{Elliptic differential opers and elliptic Calogero-Moser}
\label{sec:oval6}
\subsection{Elliptic soliton poles and the quantum Lam\'e equation}
The elliptic Calogero-Moser potential is of type~IV in the
classification of Olshanetsky and Perelomov \cite{HistOPClassicalReview}.
Its degeneration to the inverse sine-square potential gives the
trigonometric system of Section~\ref{sec:oval8}.

In 1977 Airault, McKean and Moser found that the poles of elliptic KdV solutions
obey constraints from a many-body problem \cite{HistAMM}. In 1980 Krichever
identified the motion of poles of elliptic KP solutions with
Calogero-Moser dynamics and constructed the spectral curve from the
auxiliary linear problem \cite{IntroKrichever}. This explains how
the same elliptic functions can occur in the entries of a particle
Lax matrix and in a meromorphic wavefunction. Nekrasov subsequently
realized elliptic particle systems with spin through moduli of
holomorphic bundles and Hitchin Hamiltonians \cite{IntroNekrasov}.

In the two-particle quantum problem separation of the center of mass
leaves a one-variable Schr\"odinger equation with a Weierstrass
potential. At integral Lam\'e coupling its Bloch solutions admit the
classical Hermite product formula. Felder and Varchenko recovered its
difference analogue from the two-particle Ruijsenaars problem \cite{FVB}.
Etingof and Kirillov derived elliptic Schr\"odinger equations
from affine Lie algebra traces, and Felder and Varchenko constructed
eigenfunctions by critical-level limits on a torus
\cite{HistEK,FVKZBCurve}. Kuroki and Takebe constructed an elliptic
Gaudin lattice model and its Bethe eigenvectors from the critical-level
Wess-Zumino-Witten model \cite{KurokiTakebe}. For
$\mathfrak{sl}_2$, Thompson and Varchenko related eigenfunctions of
the dynamical elliptic Bethe algebra to pairs of theta polynomials
with prescribed Wronskian \cite{TV}.

\par\smallskip\noindent\textbf{Summary of the results.}
The Kronecker permutation model gives a quantum/classical correspondence
for elliptic Calogero-Moser in every rank. Fix a source particle
configuration and prescribe the target positions. The joint eigenvalues of the commuting color-exchange
operators~\eqref{eq:ecm-color-exchange} on $\mathbb C[S_N]$ give all
$N!$ target momentum tuples on the generic level of the source Hamiltonians.
These operators are the first-order terms of the normalized inverse Felder transports at oval~3
(Section~\ref{sec:diamond-transport-limit}).

Each momentum tuple determines a particle matrix and its quotient
line on the spectral cover. On the chart of
Section~\ref{sec:ba-spectral-line} the Abel divisor is unique and
regular on every sheet for general target positions
(Section~\ref{sec:ba-regular-marking}). Ordering this divisor fixes
the horizontal flag, and successive derivatives of the
Baker-Akhiezer section give the oper flag. The top
Wronskian records the target positions. The proper minors satisfy the
differential $qq$ relations and give the nested elliptic Gaudin Bethe
equations at admissible simple roots (Propositions~\ref{prop:ecm-graded-sites}
and~\ref{prop:ecm-marked-qq}). Constructing the permutation eigenvectors
directly from admissible Bethe roots remains open. For the separate
one-point oper at positive integral coupling, the Bethe equations
express the cancellation of the apparent poles
(Proposition~\ref{prop:ecm-one-point-apparency}).

For the quantum particles we recall the commuting elliptic differential
operators and the deformation of a Jack state on an isolated nonresonant
branch \cite{QEllOshima,QEllLang}. In the mirror comparison, the wave of
the dual elliptic Calogero-Moser system at oval~4, after conjugation,
satisfies a heat equation with the ordinary quadratic Hamiltonian acting
in its spectral labels (Theorem~\ref{thm:mirror-ecm-heat}). The affine
Laumon integral also obeys a nonstationary equation
\eqref{eq:quantum-ecm-laumon}. Identifying its normalized stationary limit with the joint
particle eigenfunction at fixed elliptic modulus remains open.

On the ordered module the elliptic Dunkl equations unfold to the
Kronecker permutation connection (Proposition~\ref{rep:6-unfold}).
At the trivial flat line we compute the regularized square in
every rank, including the additive constant. The cancellation
of the three-cycles gives the coupling $g(g-\hbar)$ after
spherical restriction (Proposition~\ref{prop:ecm-dunkl-square}).
We identify the centralizers of the local energy coordinates
and of the global quadratic integral
(Proposition~\ref{prop:ecm-daha-centralizer}).

The corrected coordinates of oval~4 transfer through the same
kernel to the entire elliptic Calogero-Moser family
(Theorem~\ref{rep:46-transfer}). The two ordered sheaves are
opposite on the symmetric power of the elliptic curve, including
collisions (Theorem~\ref{rep:46-sheaf}). The dual energies are
local coordinates on a projective bundle, whereas the corrected
coordinates give global differential operators. Across the ranks
the spherical actions on the multiplicative cover come from the
stable algebra of Schiffmann and Vasserot
(Corollary~\ref{rep:46-stable}).

At a full collision the ordered integral identifies finite jet
functionals with dressed polynomial rows, coefficient by
coefficient in $\omega$ (Theorem~\ref{rep:46-jet-integral}).
The chamber and affine exchanges
(Theorems~\ref{rep:cm-wall-thm} and~\ref{rep:cm-rotation})
determine the two position periods of the ordered integral.
We recover its undressed component from first derivatives at
reflected arguments. Only the dressed average requires shifts
of the spectral labels (Theorem~\ref{thm:cm-ordered-periods}).
Equation~\eqref{eq:cm-turn-normalization} gives the change of
basis and the distinguished input in each normalization. For
$N\ge2$ and generic marks, Proposition~\ref{rep:46-frame-divisor} computes the
degree $N\,N!/2$ of the determinant divisor of a generically
independent choice of $N!$ degree-$N$ products on an Abel fiber.
The period changes respect the marked exchanges
and each finite sequence of nonzero integral dilations
(Proposition~\ref{prop:cm-period-exchange}).
On a fixed regular germ, finite ordered products of the Grekov-Zotov
currents converge locally uniformly in the lifted labels, including
at compatible collisions (Proposition~\ref{prop:cm-period-sum}).
This estimate concerns a fixed position chart. It gives no
uniform bound for evaluations at all scaled positions $mx$.
The obstruction to a
meromorphic kernel on the compact product is described in
Proposition~\ref{rep:46-compact-obstruction}.

\subsection{The one-point oper and the elliptic Calogero-Moser level}
Fix $\mathcal E_\tau=\mathbb C/(\mathbb Z+\tau\mathbb Z)$,
$\operatorname{Im}\tau>0$, the origin, and the invariant differential $du$.

\begin{definition}
On an open subset of $\mathcal E_\tau$, a differential oper consists of
a vector bundle $V$ of rank $N$, a connection $\nabla$ and a complete
flag $V_\bullet$ of subbundles. Contraction with $\partial_u$ sends
$V_i$ into $V_{i+1}$, and the induced morphisms
$\beta_i:V_i/V_{i-1}\to V_{i+1}/V_i$ are isomorphisms on the regular
locus. On a specified extension of the flag, the order of vanishing
of $\beta_i$ gives the multiplicity of a site of color $i$.
A puncture of the connection is regular singular if a meromorphic
frame gives at most a simple pole. A Miura structure is a second
complete flag preserved by $\nabla$. On the split Bloch locus it is
specified by ordering independent horizontal solution lines on which
the two periods act by characters. In determinant one we fix a
horizontal trivialization of $\det V$.
\end{definition}

For $m\in\mathbb Z_{>0}$ and $E_0\in\mathbb C$ the rank-two
one-point oper is the companion connection of the Lam\'e equation
\[
  [-\partial_u^2+m(m+1)\wp(u)]\psi=E_0\psi.
\]
In the frame $Y=(\psi,\partial_u\psi)^{\mathsf t}$ this is the
horizontal equation for
\[
 \nabla=d-
 \begin{pmatrix}0&1\\m(m+1)\wp(u)-E_0&0\end{pmatrix}du ,
 \qquad V_1=\ker(Y\longmapsto Y_1).
\]
Its determinant connection is trivial. The image of the generator
$(0,1)^{\mathsf t}$ of $V_1$ under $\nabla_{\partial_u}$ is
$(-1,0)^{\mathsf t}$, so the induced map $V_1\to V/V_1$ is an
isomorphism away from $0$. Near $u=0$ the local frame
$(\psi,u\partial_u\psi)$ gives a first-order system with a simple
pole. Its residue in the horizontal equation has eigenvalues
$-m,m+1$. Thus $0$ is a regular singular point.
To select a Miura structure, choose a common eigenline of the two
period monodromies. The jet $(\psi,\partial_u\psi)^{\mathsf t}$ of
a Bloch solution spans this horizontal line globally on the punctured
curve. A zero of $\psi$ is precisely an intersection of this line with
$V_1$ and supplies a Bethe root. The two Bloch multipliers specify
the character of the chosen solution. In the Lam\'e equation the
potential is even and the resonance is odd, so the Frobenius recurrence has zero
logarithmic obstruction. The spectral level has a direct description by a divisor on the
elliptic curve. Here $\sigma$ and $\zeta=\sigma'/\sigma$ are the
Weierstrass functions for its period lattice.

\begin{proposition}
Choose lifts of $m$ distinct points $s_a$ away from the puncture.
Write
\[
 Q_+(u)=\prod_{a=1}^{m}\sigma(u-s_a),\qquad
 \psi(u)=e^{bu}Q_+(u)/\sigma(u)^m.
\]
Then $\psi$ solves the one-point equation for some $E_0$ if and only if
\[
 b+\sum_{j\ne a}\zeta(s_a-s_j)-m\zeta(s_a)=0,
 \qquad a=1,\ldots,m.
\]
In this case $E_0=-(2m-1)\sum_a\wp(s_a)$ and the multiplier of $\psi$
along $\omega=1,\tau$ is $\exp(\omega b-2\zeta(\omega/2)\sum_a s_a)$.
\end{proposition}
\begin{proof}
The logarithmic derivative $B=\psi'/\psi$ is elliptic. At $u=s_a$
it has the form $(u-s_a)^{-1}+B_a+O(u-s_a)$, where $B_a$ is the
left side of the displayed Bethe equation. The residue of $B'+B^2$
is $2B_a$. Summing the equations gives $b=\sum_a\zeta(s_a)$ by
oddness. Near zero,
\[
 B(u)=-m/u-u\sum_a\wp(s_a)+O(u^2).
\]
Thus $m(m+1)\wp-B'-B^2$ is elliptic and holomorphic, with the
stated constant value at zero. The period formula follows from the
quasiperiodicity of $\sigma$.
\end{proof}

When $\psi(u)$ and $\psi(-u)$ are independent, their Wronskian is a
nonzero constant. Scale $Q_-(u)=\mathrm{const}\prod_a\sigma(u+s_a)$
so that
\[
 Q_+Q'_--Q_-Q'_+-2bQ_+Q_-=\sigma(u)^{2m}.
\]
The cleared Wronskian therefore has degree $2m$, twice the degree of
$Q_+$. Prescribed quantum boundary conditions restrict its two Bloch
multipliers.

To recover the particle level, use the Schr\"odinger momentum convention
and set $\Phi(x,u)=\theta'(0)\theta(x+u)/(\theta(x)\theta(u))$.
The identity $\Phi(x,u)\Phi(-x,u)=\wp(u)-\wp(x)$ gives
\[
 L(u)=\begin{pmatrix}p&i\nu\Phi(x,u)\\i\nu\Phi(-x,u)&-p\end{pmatrix},
 \qquad
 \det(\lambda-L(u))=\lambda^2+\nu^2\wp(u)-H,\quad
 H=p^2+\nu^2\wp(x).
\]
Here $x$ is relative position. For $\hbar(m+1)\to\nu$ and
$\hbar^2E_0\to H$, the same equation is the semiclassical characteristic
curve. In rank two its coefficients also match at
$\nu^2=\hbar^2m(m+1)$ and $H=\hbar^2E_0$.

A particle point additionally requires a spectral line. To retain the
bundle in the semiclassical limit, take $\hbar m\to\nu\ne0$ and choose
the following determinant-one logarithmic lattice
\cite[\S5]{StandaloneECM}. Away from zero use
$(\psi,-i\hbar\partial_u\psi)^{\mathsf t}$. On a disk about zero
replace the second component by $-i\hbar(\partial_u+m/u)\psi$.
Substitution in the Lam\'e equation gives the limiting Higgs field
\[
 \begin{pmatrix}
 i\nu/u&1\\
 H-\nu^2\bigl(\wp(u)-u^{-2}\bigr)&-i\nu/u
 \end{pmatrix}du .
\]
The lower off-diagonal entry of the unipotent transition tends to
$-i\nu/u$. It represents a nonzero extension class, since no elliptic
function has a single simple pole. The limiting bundle is therefore a
nonsplit extension of the trivial line by itself. Both particle lines
specialize to the same degree-zero line, giving a collision point on
the completed generic level. Imposing $p=0$ instead selects the
collision-free turning point $\wp(x)=H/\nu^2$ modulo particle exchange.

There is a simple obstruction to identifying the Bethe roots with the
momenta on an arbitrarily chosen position slice. For $m=1$ the Bethe
energy map $s\mapsto-\wp(s)$ has three finite branch values. For fixed
$x$, the map $p\mapsto p^2+\nu^2\wp(x)$ has one. Even after an affine
energy renormalization these two double covers cannot be isomorphic.
In higher rank the one-point Fourier family has regular split
partial Wronskians of degrees $im$ for $1\le i<N$. The last simple
root carries the source $Nm[0]$. The classical spectral-line construction
gives a particle matrix on the locus where its pushforward splits into
distinct degree-zero lines. Extending the construction to nonregular
levels, and relating the one-point Bethe characters to a specified regular
particle slice, remain open for this one-point realization.
\subsection{From the quantum spectral equation to a one-point oper}
The single puncture on the elliptic curve has an independent origin in the Fourier transform of a quantum spectral equation. We spell out the ordering, since it determines both the coupling and the accessory parameter. In the conventions of \cite{GN,NPSFourier} let $\mathfrak q=e^{2\pi i\tau}$, let $n$ be the mass parameter, and let $\mathcal Y$ be monic of degree two. The right-ordered equation for the wavefunction $\Psi$ reads
\[
 \sum_{l\in\mathbb Z}(-1)^l\mathfrak q^{l(l+1)/2}
 \mathcal Y(w-\hbar n(l+1))\Psi(w-\hbar l)=0 .
\]
In the Fourier series in $u$ put $\widehat w=\hbar\partial_u/(2\pi i)$. Translating the argument of the wavefunction by $\hbar l$ changes the polynomial argument into $w-\hbar-\hbar(n-1)(l+1)$. Expand this quadratic at $w-\hbar$. Each factor $l+1$ differentiates the theta series. More precisely, in the multiplicative Fourier frame set $\Theta(u)=\sum_{j\in\mathbb Z}(-1)^j\mathfrak q^{j(j-1)/2}e^{2\pi iju}$. Up to a nonzero common Fourier prefactor the equation becomes
\[
 \bigl[\Theta\mathcal Y(\widehat w-\hbar)
 -a\Theta'\mathcal Y'(\widehat w-\hbar)+a^2\Theta''\bigr]\chi=0,
 \qquad a=\frac{\hbar(n-1)}{2\pi i}.
\]
All theta coefficients act on the left. These manipulations hold as formal power series in $\mathfrak q$ or on domains of normal convergence. Directly eliminating the first-derivative term by $\psi=e^{-2\pi iu+(\pi i/\hbar)\mathcal Y'(0)u}\Theta^{1-n}\chi$ yields
\[
 [-\partial_u^2+n(n-1)\wp(u)]\psi=E\psi,
 \quad
 E=\Big(\frac{2\pi i}{\hbar}\Big)^2
    \Big(\mathcal Y(0)-\tfrac14\mathcal Y'(0)^2\Big)
       -2\zeta(1/2)n(n-1).
\]
Indeed $-(\log\Theta)''=\wp+2\zeta(1/2)$ since the multiplicative and odd theta frames differ by an exponential. Completing the square in $\mathcal Y$ explains why only the displayed translation-invariant combination of its two coefficients occurs. The branch $n=m+1$ gives the coupling used in the Hermite equations. A choice of Fourier lattice fixes a lifted Bloch multiplier; it must be matched to the multiplier obtained from the divisor of the oper solution \cite{StandaloneECM}.

For general $N$ one can absorb the affine change of the differential variable into a centered monic $\mathcal Y$, and choose the odd theta frame after an exponential regauging. The operator before removing its subprincipal term is
\[
 \mathcal D_{\mathcal Y}\chi=
 \frac{1}{\theta(u)}\sum_{k=0}^N\frac{(-m)^k}{k!}
       \theta^{(k)}(u)\mathcal Y^{(k)}(\partial_u)\chi=0 .
\]
The $k=1$ summand contributes $-Nm\theta'/\theta$ to the subprincipal coefficient. Thus $\psi=\theta^{-m}\chi$ gives the determinant-one oper. The companion form uses the flag of jets, and in the local jet frame of $\chi$ all lower coefficients have at most a simple pole. Its indicial polynomial is
$r(r-1)\cdots(r-N+2)(r-N+1-Nm)$. For $m$ a positive integer the meromorphic normalized solutions have exponents
\[
 -m,\ 1-m,\ldots, N-2-m,\ (N-1)(m+1).
\]
The indicial calculation supplies the exponents. Vanishing of logarithmic solutions at the resonant index is the apparency assertion. Appendix~\ref{app:apparency} gives the deformation proof of \cite{StandaloneECM}. It constructs an open set of these operators from meromorphic Wronskians at fixed elliptic modulus. In the theta gauge the last Frobenius compatibility is polynomial in the centered coefficients, so vanishing on that open set proves the assertion for the entire polynomial family. This is the step that permits a full flag of single-valued local solutions at the marked point.

\subsection{Coalescing sites and the quadratic Hamiltonian}
There is a representation-theoretic check on the integer coupling. Coalesce $Nm$ fundamental sites and take the symmetric Cartan component of the tensor product, with Dynkin reversal if the source is on the last node. The central-weight monomial in $\operatorname{Sym}^{Nm}\mathbb C^N$ is $v=(x_1\cdots x_N)^m$. In the polynomial representation $e_{ij}=x_i\partial_{x_j}$, one has $e_{ij}e_{ji}v=m(m+1)v$ for $i\ne j$. After subtraction of the diagonal collision term in the Knizhnik-Zamolodchikov-Bernard connection the quadratic Hamiltonian on this line has exactly the scalar elliptic CM coupling $m(m+1)$, up to the standard additive function of the modulus \cite{FVKZBCurve,StandaloneECM}. The individual site Hamiltonians have collision poles. Their regularization depends on the internal channel, which explains why the quadratic calculation by itself only fixes one fused operator.
\subsection{The one-point system in general rank}
In rank $N$ take the determinant-one companion connection of the
normalized scalar equation above. Away from $0$ its fiber consists of
jets $(\psi,\psi',\ldots,\psi^{(N-1)})$ at the specified point.
The rank-$i$ oper subbundle is the kernel of the projection to the first
$N-i$ jet coordinates. The superdiagonal of the companion matrix
identifies the consecutive graded lines. On the split Bloch locus,
ordering $N$ independent simultaneous period eigenlines gives a
horizontal flag of solution jets. A choice of this flag is the Miura
marking. The Wronskians of the first $i$ Bloch solutions are its
minors. At $0$ the integer $m>0$ fixes the exponents computed above.
In the sigma frame take $q_i$ of degree $im$, $q_0=1$, $q_N=\sigma^{Nm}$, $\sum\gamma_i=0$. Form
\[
 b_i=\gamma_i+\partial_x\log(q_i/q_{i-1})-m\zeta(x),\qquad
 \mathcal D=(\partial_x-b_N)\cdots(\partial_x-b_1).
\]
With $s_{i,a}$ denoting the roots of $q_i$, the cancellation of
poles has the following local form.

\begin{proposition}\label{prop:ecm-one-point-apparency}
Fix compatible sigma product frames for the $q_i$ and suppose their
proper zeros are simple, disjoint from $0$ and pairwise distinct
across colors.
Write $C_{ij}$ for the Cartan matrix of type $A_{N-1}$. The scalar
operator $\mathcal D$ has holomorphic coefficients at every proper
root if and only if
\[
 0=\gamma_{i+1}-\gamma_i+Nm\,\delta_{i,N-1}\zeta(s_{i,a})
 -\sum_{(j,b)\ne(i,a)} C_{ij}\zeta(s_{i,a}-s_{j,b}).
\]
\end{proposition}
\begin{proof}
The $b_i$ sum to zero, so the subprincipal coefficient vanishes.
At a simple root put $y=x-s_{i,a}$. The two adjacent factors have
$b_i=1/y+c+O(y)$ and $b_{i+1}=-1/y+d+O(y)$. Their product has
holomorphic subprincipal coefficient. The zero-order coefficient is
$b_{i+1}b_i-b_i'=(d-c)/y+O(1)$.
All other factors are regular there. For the converse the pole
contributes $(d-c)/y$ to the coefficient of
$\partial_x^{N-2}$. Thus it must vanish. Expanding the sigma products
in $d-c$ gives the displayed equation, including the contribution of
$q_N$ when $i=N-1$.
\end{proof}
Prescribing the two period multipliers requires the Abel sums and
the corresponding choices of exponential characters as well. For
$N=2$, the equation reduces to the Hermite system above after taking
$\gamma_1=b$ and $\gamma_2=-b$. The fixed-position construction below
starts with a spectral line and has a different degree for its
interior minors.
\subsection{The Baker-Akhiezer oper at fixed particle positions}
\label{sec:ecm-fixed-ba-oper}
Fix a source configuration with positions $t_i$ and momenta $h_i$,
and prescribe new positions $z_i$ on $\mathcal E_\tau$. We seek the
momenta $p_i$ at these positions for which the two particle matrices
have the same spectral curve. We work at $\nu\ne0$ with reduced,
disjoint source and target divisors on the spectral chart of
Section~\ref{sec:ba-spectral-line}. In particular the finite part
on the complementary residue eigenspace has simple spectrum.
In the holomorphic momentum convention the Kronecker function and
the source Lax matrix are
\[
 \Phi(v,u)=\frac{\theta'(0)\theta(v+u)}{\theta(v)\theta(u)},\qquad
 L_{ij}(u;t,h)=
 \begin{cases}
 h_i,& i=j,\\
 \nu\Phi(t_i-t_j,u),&i\ne j.
 \end{cases}
\]
We normalize the characteristic curve to obtain a cover of genus $N$,
\[
  \det\bigl(\lambda I-L(u;t,h)\bigr)=0,\qquad
  \pi:C\longrightarrow\mathcal E_\tau,\quad P\longmapsto u .
\]
The oper lives on a second copy of $\mathcal E_\tau$, in the variable $x$
of the Baker-Akhiezer section. The source particle point fixes the
degree-$(N-1)$ spectral line $\mathcal M_0$ on $C$. Over a simple
eigenvalue its fiber is the one-dimensional cokernel of
$\lambda I-L(u;t,h)$. Write $B_x=\mathcal O_{\mathcal E_\tau}([x]-[0])$.
In the chosen theta frame the source bundle splits, and the projection
formula gives
\[
 \pi_*\mathcal M_0\simeq\bigoplus_{j=1}^N B_{-t_j},\qquad
 H^0(C,\mathcal M_0\otimes\pi^*B_x)
 \simeq\bigoplus_{j=1}^N H^0(\mathcal E_\tau,B_{x-t_j}).
\]
A degree-zero line on an elliptic curve has a nonzero section exactly
when it is trivial. Thus a section appears precisely at a source
position $x=t_j$.
Let $P_+$ be the distinguished unramified point over $u=0$.
Its direction is $e=(1,\ldots,1)^{\mathsf T}$. Off the source
divisor there is a unique section of
$\mathcal M_0(P_+)\otimes\pi^*B_x$ with leading pole coefficient
one at $P_+$. Denote it by $\chi(x,P)$ as in
Section~\ref{sec:amsreader-evaluation}. The normalized wave and its
exponential factor are
\[
 \psi_0(x,P)=e^{x\Gamma(P)}\chi(x,P),\qquad
 \Gamma(P)=\frac{\lambda(P)}{\nu}+\zeta_A\bigl(\pi(P)\bigr),
 \qquad \zeta_A=\frac{\theta'}{\theta}.
\]
In the split bundle the section $\chi$ is represented by the
column $(\Phi(t_j-x,u))_j$. Each component has the required
multipliers in $u$ and its pole has residue one, so the principal
part is exactly $e/u$. Uniqueness follows from the vanishing off
the source divisor. At a simple eigenvalue, evaluation in a frame
of the quotient line pairs this column with a left eigenvector.
This explains the eigenvector formula in
Section~\ref{sec:ecm-differential-reconstruction}.

Over $u=0$ the simple pole of $\zeta_A(u)$ cancels the pole of
$\lambda(P)/\nu$ on every sheet except $P_+$, where $\Gamma(P)$
has principal part $N/u$.

Choose $N$ distinct regular points $P_a$ on $C$ over $u_a\ne0$,
with compatible lifts of the $u_a$. Set
\[
 u_a=\pi(P_a),\qquad
 \gamma_a=\Gamma(P_a),\qquad \psi_a(x)=\psi_0(x,P_a).
\]
In the period frames of the evaluation lemma,
$e^{-\gamma_a x}\psi_a(x)$ has multipliers $1,e^{2\pi i u_a}$.
The wave itself is therefore a meromorphic section of the flat line
$F_a$ on the $x$-curve with multipliers
\[
 \psi_a(x+1)=e^{\gamma_a}\psi_a(x),\qquad
 \psi_a(x+\tau)=e^{\tau\gamma_a+2\pi i u_a}\psi_a(x).
\]

\begin{definition}\label{def:ecm-fixed-ba-oper}
Order the $P_a$ and form the rank-$N$ bundle
$V=\bigoplus_{a=1}^N F_a$ with flat connection $\nabla=d$ in the
constant-multiplier frames on the cover. The evaluated section
$s=(\psi_1,\ldots,\psi_N)^{\mathsf t}$ determines the oper flag.
Writing $V_0=0$ and taking the saturated spans in $V$, set
\[
 V_i=\operatorname{sat}_V
   \langle s,\partial_xs,\ldots,\partial_x^{i-1}s\rangle,
 \qquad 1\le i\le N.
\]
We work where the $N$ jets are generically independent, so $V_N=V$.
The horizontal flag of the Miura oper is the ordered sequence of tail
sums $\bigoplus_{a>i}F_a$, of rank $N-i$.
\end{definition}

Locally, saturation intersects the meromorphic span of the jets with
the sheaf of holomorphic sections of $V$. At a source $t_j$, for
example, one can start with $(x-t_j)s$ to clear the pole. The product
rule gives the same meromorphic spans at every order. Differentiating
the jets gives the successive maps of line bundles
\[
 \beta_i:V_i/V_{i-1}\longrightarrow
              (V_{i+1}/V_i)\otimes\Omega^1_{\mathcal E_\tau}.
\]
Where the full Wronskian is regular and nonzero, each $\beta_i$ is
an isomorphism. A simple zero of $\beta_i$ is a site of color $i$.

The target positions now select the admissible divisors $\sum_aP_a$.
With $\mathcal M=\mathcal M_0(NP_+-\sum_aP_a)$, the evaluation
lemma gives
\[
 e^{-x\sum_a\gamma_a}
 \operatorname{Wr}_x(\psi_1,\ldots,\psi_N)
 \ \propto\ \frac{\tau_{\mathcal M}(x)}{\tau_0(x)},\qquad
 \tau_0(x)=\prod_{j=1}^N\theta(x-t_j).
\]
Indeed, at a regular $x$ the exponential-stripped jets are a basis
of sections of $\mathcal M_0(NP_+)\otimes\pi^*B_x$ with successive
pole orders $1,\ldots,N$ at $P_+$. Their evaluation determinant
vanishes when a nonzero section vanishes at every $P_a$, equivalently
when $H^0(C,\mathcal M\otimes\pi^*B_x)\ne0$. This is the zero
condition defining the determinant theta section $\tau_{\mathcal M}$.
For our prescribed target it reads
\[
 \operatorname{div}(\tau_{\mathcal M})=\sum_{j=1}^N[z_j],
 \qquad
 \sum_{a=1}^N u_a=\sum_{j=1}^N(z_j-t_j)\quad\text{in }\mathcal E_\tau .
\]
The second equality follows from the period multiplier of the first.
On the nonspecial Abel chart, a given target spectral line
$\mathcal M$ determines the unordered divisor uniquely as the zeros
of the unique section up to scale of
$\mathcal M_0(NP_+)\otimes\mathcal M^{-1}$. An ordering of those
zeros selects the horizontal flag. Several target spectral lines may
have the same prescribed positions. The top Wronskian acquires only
the sign of a reordering, while a proper minor records which points
come first. Thus the Bloch multipliers are outputs of the marking
and can vary among solutions with the same prescribed positions.
\begin{proposition}\label{prop:ecm-graded-sites}
Suppose the source and target divisors are reduced and disjoint and
the retained evaluation vector has nonzero residue at each source.
The saturated oper has a simple site of color $1$ at each $t_j$ and
of color $N-1$ at each $z_j$. In rank two their multiplicities belong
to the same color.
\end{proposition}
\begin{proof}
At $t_j$ put $y=x-t_j$. The left eigenvector equation for
$L(u;t,h)$ fixes the constant term of every wave with a given
residue, as computed in Section~\ref{sec:ecm-differential-reconstruction}. For the evaluation
vector this gives
\begin{equation}\label{eq:ecm-source-jet}
 \left.\partial_x(ys)\right|_{x=t_j}
     =\frac{h_j}{\nu}\left.(ys)\right|_{x=t_j}.
\end{equation}
Thus the derivative of the holomorphic generator is still in $V_1$
at $t_j$, so $\beta_1$ vanishes there. The top Wronskian of $ys$ is
$y^N$ times that of $s$ and has order $N-1$. In a local frame
adapted to the saturated flag, the coefficient of the $(k+1)$st
graded line in the $k$th jet is $\beta_1\cdots\beta_k$ up to a
unit. Taking the determinant gives
\[
 N-1=\sum_{i=1}^{N-1}(N-i)\operatorname{ord}_{t_j}\beta_i .
\]
The contribution of $\beta_1$ exhausts the order at the source.
At a simple target the top determinant has order one. Its generator
cannot have a common zero there, since that would contribute at
least $N$. Only $\beta_{N-1}$ can account for this order.
\end{proof}
In rank two the cyclic line is $\mathcal O(-[t_1]-[t_2])$. Its first
projection vanishes where $V_1$ meets the horizontal line $F_2$.
After clearing the source poles this projection has two zeros, counted
with multiplicity. These are the two Bethe roots. The sole graded
map $\beta_1$ has four zeros, the sites $t_1,t_2,z_1,z_2$. To see how
all four enter the same equation, write the two cleared projections as
\[
 q_1(x)=\tau_0(x)e^{-\gamma_1x}\psi_1(x),\qquad
 q_1^-(x)=\tau_0(x)e^{-\gamma_2x}\psi_2(x).
\]
The determinant for the two waves then reads
\[
 \operatorname{Wr}_x\!\left(q_1,e^{(\gamma_2-\gamma_1)x}q_1^-\right)
 \ \propto\ e^{(\gamma_2-\gamma_1)x}
       \prod_{j=1}^2\theta(x-t_j)\theta(x-z_j).
\]
This is the elliptic Wronskian of Thompson and Varchenko for four
fundamental sites, with $2\pi i\mu=\gamma_1-\gamma_2$ and
$\mu\notin\mathbb Z$ in their nonresonant construction
\cite[Eq.~(5.4), Lemma~9.3]{TV}. Here the marked spectral points
determine $\mu$, and the fixed momenta $h_j$ prescribe the source
expansions of the waves. The same construction gives the nested
relations \eqref{eq:ecm-ba-qq} and \eqref{eq:ecm-ba-bethe} below.

In higher rank the two end-node site factors are
$\prod_j\theta(x-t_j)$ and $\prod_j\theta(x-z_j)$. Each cleared
proper principal minor has degree $N$ by the evaluation lemma.
In the elliptic Gaudin equations these are the weights of $N$ vector
sites at $t_j$ and $N$ dual vector sites at $z_j$. Their sum is
$N(\omega_1+\omega_{N-1})=N\sum_{i=1}^{N-1}\alpha_i$, which
accounts for $N$ roots of each simple color in the zero-weight sector.
The dynamical Gaudin eigenfunctions take values in the zero-weight
space of this tensor product \cite{FVKZBCurve}. Already for $N=2$
that space has dimension six. The two color assignments in the
permutation model require a further identification at the level
of states.
For simple roots, disjoint adjacent divisors, compatible automorphies
and nontrivial relative Bloch characters, Section~\ref{sec:ecm-differential-reconstruction}
reconstructs the adjacent minors by integrating a differential with
zero residues.

The reconstruction in Section~\ref{sec:ba-spectral-line} gives
$\pi_*\mathcal M\simeq\bigoplus_{j=1}^N B_{-z_j}$. In this splitting,
multiplication by $\lambda$ pushes forward to the target matrix
$L(u;z,p)$. It acts on the same
spectral cover, hence
\[
 \det\bigl(\lambda I-L(u;z,p)\bigr)
       =\det\bigl(\lambda I-L(u;t,h)\bigr)
       \qquad\text{for all regular }u.
\]
The momenta $p_i$ can also be read as joint eigenvalues on the
permutation sector. Write $\pi(i)$ for the color at site $i$. Each
color occurs once, and the elliptic parameters $t_a$ and diagonal
weights $h_a$ belong to the colors. The color-exchange Hamiltonian
at site $i$ acts by
\begin{equation}
 (B_i v)_\pi=h_{\pi(i)}v_\pi+
 \nu\sum_{j\ne i}\Phi(z_i-z_j,t_{\pi(i)}-t_{\pi(j)})
                    v_{\pi\circ(ij)} .
 \label{eq:ecm-color-exchange}
\end{equation}
The assignment $\pi\circ(ij)$ interchanges the colors at $i$ and $j$.
All positions $z_a$ stay fixed. These commuting matrices are the
first-order terms of the normalized inverse Felder transports along
$3\to6$ (Section~\ref{sec:diamond-transport-limit}).
The elliptic Dunkl substitution identity gives the same characteristic
polynomial for every joint tuple $p$. Generic simplicity gives $N!$
tuples, exhausting the fiber since the leading homogeneous parts of the
level equations are the elementary symmetric polynomials in $p$.
For $N=2$ take the assignments $(1,2),(2,1)$ in this order and put
$t=t_1-t_2$, $z=z_1-z_2$. Then
\[
 B_1=\begin{pmatrix}h_1&\nu\Phi(z,t)\\
                     \nu\Phi(z,-t)&h_2\end{pmatrix}.
\]
The off-diagonal entries exchange the two colors. With $h_2=-h_1$
the two eigenvalues $p$ satisfy
\[
 p^2=h_1^2+\nu^2[\wp(z)-\wp(t)] .
\]
It follows from the product of the two exchange entries of $B_1$.
Thus on the generic chart each joint eigenline supplies a point on the
particle fiber and, after ordering its Abel divisor, a marked oper.

The connection to oval~4 can be stated in a common theta frame.
Translate the centered degree-$N$ Wronskian to the standard frame and
expand it in the $N$ sections $\theta_{k/N}(Nx\mid N\tau)$. Its
projective coefficient vector $[\Theta_0:\cdots:\Theta_{N-1}]$
is fixed by its zero divisor. In Marshakov's frame \cite{Mar} this identifies
the dual Hamiltonians $\Theta_k/\Theta_0$ where $\Theta_0\ne0$.
The auxiliary curve at oval~6 fixes the action periods
$\oint\lambda\,du$ in a local choice of cycles. Its exchange eigenlines
therefore describe the fixed-action slice on the common chart.
Whether this slice admits a Gaudin description at a single fixed
A-multiplier remains a separate question.

\subsubsection{Recovering a Kronecker permutation eigenline}
\label{sec:ecm-marked-eigenlines}
For the converse on the permutation space, fix the source $(t,h)$, target positions $z$, modulus
and coupling. Given a solution of the elliptic Gaudin root equations
\eqref{eq:ecm-ba-bethe}, one would like to construct a simultaneous
eigenvector of the $B_i$ in \eqref{eq:ecm-color-exchange}. In rank two
a reduction of the four-site dynamical Gaudin problem must select the
two permutation eigenlines from states depending on a Cartan variable
and valued in the six-dimensional zero-weight space \cite{FVKZBCurve,TV}.
It must recover the individual site eigenvalues for each line.
There is also a test at the level of the normalized waves. At every
source $t_j$ the constant coefficient must equal $h_j/\nu$ times the
residue by \eqref{eq:ecm-source-jet}. Vanishing of the residues at the
Bethe roots alone does not specify these source coefficients.

In general rank the vector and dual vector sites above give a candidate
Gaudin problem with the required root counts. One still needs to
construct all $N!$ permutation eigenlines from admissible roots,
account for the ordering of their Abel divisors, and match their marked
Wronskians. A complementary problem is to construct operators on the
permutation space by a trace over an auxiliary representation, with the
partial theta minors as their eigenvalues.
At a simple joint spectrum, Section~\ref{sec:diamond-transport-limit}
proves that the Felder spectral projectors specialize locally to the
Kronecker projectors. A construction from Bethe vectors would also have
to recover the marked Wronskians in this limit.

\subsection{Differential reconstruction from the principal minors}
\label{sec:ecm-differential-reconstruction}
Write $\tau_0(x)=\prod_j\theta(x-t_j)$. Assume $\nu\ne0$, nonvanishing source residue rows, and simple proper roots disjoint from all neighboring and source divisors. Write $q_0=q_N=1$. Use product theta frames, since an extra exponential changes the logarithmic derivative by a constant. In the period frames of the evaluation construction the interior functions are
\[
 q_i=\tau_0(x)e^{-x\sum_{a\le i}\gamma_a}\operatorname{Wr}(\psi_1,\ldots,\psi_i),
 \qquad
 \sum_{b=1}^{N}s_{i,b}=\sum_jt_j+\sum_{a\le i}u_a\quad\text{in }\mathcal{E}_\tau .
\]
Although differentiating the columns raises their individual pole orders, the exterior jet determinant has only the common pole divisor cleared by $\tau_0$. Indeed near a simple source each column has a simple pole, and in a Laurent-adapted basis of the column space the orders can be taken at least $-1,0,1,\ldots,i-2$. A simple pole of the Wronskian alone would not follow from this bound. The evaluation functions in this construction have a common apparent-source jet constraint: at a source the expansion of a pole-free linear combination starts at order at least one. In the chosen frame the source row relates the constant coefficient to the pole coefficient by the same scalar for all columns. This improves the orders to $-1,1,2,\ldots,i-1$, and subtracting the derivative orders $0,1,\ldots,i-1$ gives $-1$. One can see the constraint directly from the left eigenvector equation in the next paragraph. The automorphies now give degree $N$ for every cleared interior minor.

Form the Wronskian with ordered columns $P_1,\ldots,P_{i-1},P_{i+1}$.
Clearing it by $\tau_0$ and stripping the exponential for these columns
gives the adjacent minor $q_i^-$.
Put $\Delta_i=\gamma_{i+1}-\gamma_i$ and let $a_{ij}$ be the Cartan
matrix of $A_{N-1}$. Denote the two source and target products by
$\tau_0$ and $\tau_z$, and put
$\Lambda_i=\tau_0^{\delta_{i1}}\tau_z^{\delta_{i,N-1}}$.

\begin{proposition}\label{prop:ecm-marked-qq}
On the separated chart above, with compatible theta frames and the
constant in the top determinant absorbed into $\tau_z$, the adjacent
minor identity and the Bethe equations are
\begin{align}
 q_i(q_i^-)' -q_i'q_i^-+\Delta_i q_i q_i^- &=\Lambda_iq_{i-1}q_{i+1},\label{eq:ecm-ba-qq}\\
 0&=\Delta_i+(\log\Lambda_i)'(s_{i,b})
  -\sum_{(j,c)\ne(i,b)}a_{ij}\zeta_A(s_{i,b}-s_{j,c}).\label{eq:ecm-ba-bethe}
\end{align}
For a nontrivial relative character, the root equations with the given
automorphies reconstruct each adjacent minor from these principal minors.
\end{proposition}
\begin{proof}
For the unstripped determinants the Wronskian of the two adjacent
$i$-minors is the product of the common $(i-1)$-minor and the
$(i+1)$-minor, by the Jacobi determinant identity. Restoring the
exponentials gives $\Delta_i$. Clearing the common pole cancels the
interior powers of $\tau_0$ and leaves precisely the end factors.
Dividing \eqref{eq:ecm-ba-qq} by $q_i^2$ and using an integrating
factor gives the meromorphic differential
$e^{\Delta_i x}\Lambda_i q_{i-1}q_{i+1}\,dx/q_i^2$.
At a simple root its residue vanishes exactly when
\eqref{eq:ecm-ba-bethe} holds.
After integration, translating by each period gives an affine transformation of a primitive. The commuting translations have one common fixed origin if at least one multiplicative character differs from one. With this choice, multiplying the primitive by $e^{-\Delta_i x}$ recovers the meromorphic quotient $q_i^-/q_i$, and multiplying by $q_i$ recovers the holomorphic adjacent minor.
\end{proof}
This reconstruction is conditional on the spectral curve and its marked
$P_a$. The residue equations reconstruct one adjacent minor at a time.

For two sites, let $h_2=-h_1$, $t=t_1-t_2$ and choose a regular point $(u,\lambda)$ of
\[
 \lambda^2=h_1^2+\nu^2(\wp(u)-\wp(t)).
\]
One left eigenvector is $v=(\nu\Phi(-t,u),\lambda-h_1)$ wherever this pair is nonzero. With $\gamma=\lambda/\nu+\zeta_A(u)$, a wave in a local frame is
$\psi(x)=e^{\gamma x}\sum_j v_j\Phi(t_j-x,u)$.
In its Laurent expansion at $x=t_i$ the residue is $-e^{\gamma t_i}v_i$. The constant is $e^{\gamma t_i}[(\zeta_A(u)-\gamma)v_i+\sum_{j\ne i}v_j\Phi(t_j-t_i,u)]$. The left eigenvector equation makes the ratio of constant to residue $h_i/\nu$, independent of the spectral point. This verification works with $N$ summands. Two such waves give the scalar equation
\[
 \mathcal D f=\frac{\operatorname{Wr}(\psi_1,\psi_2,f)}
                       {\operatorname{Wr}(\psi_1,\psi_2)}=0.
\]
This monic scalar equation has $\partial_x$ coefficient $-(\log\operatorname{Wr})'$. Multiplying each solution by $\operatorname{Wr}^{-1/2}$ gives a local determinant-one lift; at a simple zero or pole its central character is $-1$. In rank $N$ the multiplier is $\operatorname{Wr}^{-1/N}$ with a chosen local root. Taking one minor instead of two singles out the ordered horizontal line. Taking the determinant of multiplication on the pushforward recovers the particle curve and both signs of $p$ at a target $z$.
\subsection{From the Felder to the Kronecker permutation model}
\label{sec:diamond-transport-limit}
The degeneration $3\to6$ preserves the permutation state space. The normalized observables of the Felder permutation model yield the Hamiltonians of the Kronecker permutation model to first order in the step. Take distinct site positions $z_i$ and distinct color positions $t_a$ on the elliptic curve in fixed lifts, away from all the poles below. Fix $h_a$ and $\nu$, set $\eta=\nu\epsilon$, and use $-t_a$ for the \emph{auxiliary eRS positions}. On the permutation sector at oval~3 let $Y_i^{\rm op}(\epsilon)$ be the ordered inverse transport of \eqref{eq:felder-permutation-observables}, with diagonal inverse twist
\[
 (K^{-1})_{aa}
 =\exp\!\left(\epsilon\Big[h_a+
    \nu\sum_{b\ne a}\zeta_A(t_a-t_b)\Big]\right),
 \qquad \zeta_A=\theta'/\theta .
\]
The site-normalized operator is
\[
 \widetilde Y_i(\epsilon)=
 \exp\!\left(\epsilon\nu\sum_{j\ne i}\zeta_A(z_i-z_j)\right)
 Y_i^{\rm op}(\epsilon).
\]
Then for any finite $N$ on this sector,
\[
 \widetilde Y_i(\epsilon)=I+\epsilon B_i+O(\epsilon^2),\qquad
 (B_i f)_\pi=h_{\pi(i)} f_\pi+
 \nu\sum_{j\ne i}\Phi(z_i-z_j,t_{\pi(i)}-t_{\pi(j)})
                     f_{\pi\circ(ij)} .
\]
Here $\pi$ labels the colors at the sites and
$\Phi(v,d)=\theta'(0)\theta(v+d)/(\theta(v)\theta(d))$.
To verify the formula take $d=t_{\pi(i)}-t_{\pi(j)}$, $v=z_i-z_j$.
The diagonal entry of the inverse crossing is
$\Phi(-d,\eta)/\Phi(v,\eta)$, whose expansion begins with
$1-\eta[\zeta_A(d)+\zeta_A(v)]$.
Its exchange entry is $-\Phi(-d,-v)/\Phi(v,\eta)
=\eta\Phi(v,d)+O(\eta^2)$.
Both identities follow from $\Phi(u,\eta)=\eta^{-1}+\zeta_A(u)+O(\eta)$
and the oddness of $\theta$. To first order the contributions from the factors in the ordered product add. Each remaining color occurs once. The color sum cancels against the inverse twist and the site sum against the external scalar. This gives precisely the Kronecker permutation Hamiltonian $B_i$ in \eqref{eq:ecm-color-exchange}.

At $\epsilon=0$ all the normalized transports equal the identity. A simple eigenline of a generic linear combination of the $B_i$ can nevertheless be recovered as a limit. Indeed the commuting matrices
$(\widetilde Y_i(\epsilon)-I)/\epsilon$ extend holomorphically to zero. If a combination $\sum_i c_i B_i$ has simple spectrum, its rank-one spectral projectors continue holomorphically from zero by a small-contour resolvent integral. The deformed matrices preserve those lines, and their eigenvalues have the displayed first-order limit. This gives a local comparison at a simple joint spectrum. The formula concerns the finite site transports. Identifying normalized Baxter operators and their eigenvalues through the same limit still requires an auxiliary-space construction.

The hypotheses for recovery of an oper at oval~3 are stronger than a tuple of root equations. The Baker-Akhiezer evaluation points $P_a$ must lie on the fixed normalized spectral curve, with compatible characteristics for the partial minors. On the flag chart the first $j$ evaluation rows must have rank $j$ for $j<N$ wherever the regular flag is required, after removing the prescribed common factors. The top Wronskian may vanish at the prescribed sites there. Local cancellation at a simple root determines neither the global characteristics nor the proper-row condition at every point.

\subsection{The nodal limit to oval 8 and the ordinary elliptic face}
\label{sec:limit-6-8}
Use $Q=e^{2\pi i\tau}$ and $\epsilon$ as independent parameters. Divide the odd theta function by its common leading constant, so that $\theta_0(x)=\sin\pi x$. On a compact set of lifts away from theta denominators, $\theta_Q$, $\zeta_Q=\theta_Q'/\theta_Q$ and the regularized crossing factors are holomorphic in $Q$ at zero. The coupling is $\eta=\nu\epsilon$. In the matrix normalization of oval 3 put
\[
 Y_j=\exp\bigl(\epsilon[p_j-\nu\sum_{k\ne j}\zeta_Q(z_j-z_k)]\bigr).
\]
Then $A_jY_j=1+\epsilon p_j+O(\epsilon^2)$. Spectral reflection is essential to the following formula:
\[
 L^R_Q(-u)=I+\epsilon\{L^C_Q(u)^{\mathsf T}+\nu\zeta_Q(u)I\}
             +O(\epsilon^2).
\]
For $i\ne j$, use $-\Phi(v,-u)=\Phi(-v,u)$. The diagonal theta quotient is $\theta_Q(-u-\eta)/\theta_Q(-u)=1+\eta\zeta_Q(u)+O(\eta^2)$. In particular the polynomial
\[
 \epsilon^{-N}\det\left((1+\epsilon[a+\nu\zeta_Q(u)])I-L^R_Q(-u)\right)
\]
extends holomorphically to the two-parameter origin with value $\det(aI-L^C_0(u))$. Indeed before taking the determinant every entry is divisible by $\epsilon$. This proves commutation of the two limits for every coefficient and for the correspondingly normalized principal minors. It allows $p_j$ to vary holomorphically on a simple joint spectral branch. On the auxiliary side one uses positions $-t$ and the inverse twist of Section~\ref{sec:diamond-transport-limit}, giving $A_j(-t)(K^{-1})_{jj}=1+\epsilon h_j+O(\epsilon^2)$. At fixed $u$, replacing every $t_i$ by $-t_i$ transposes the off-diagonal eCM kernel and preserves its determinant. The comparison of marked Baker-Akhiezer columns uses the simultaneous reflections of spectral coordinate, evaluation argument and both site tuples in Section~\ref{sec:limit-3-5}.

\subsubsection{The two nodal pencils}
Introduce $U=e^{2\pi i u}$, $t=e^{2\pi i\eta}$. At $Q=0$ the coefficient multiplier $\sin\pi(u-k\eta)/\sin\pi u$ is $e^{i\pi k\eta}(1-Ut^{-k})/(1-U)$. If $P(a)$ is the characteristic polynomial at $U=0$, the entire nodal pencil becomes
\[
 \det(aI-L^R_0(u))=\frac{P(a)-Ut^{-N}P(ta)}{1-U}.
\]
A representative of the endpoint matrix has entries
$-\sin(\pi\eta)[\cot\pi(z_i-z_j-\eta)-i] A_jY_j$, where the $A_j$ are now trigonometric. This follows from $\Phi_0(v,u)=\pi(\cot\pi v+\cot\pi u)$ and $\cot\pi u\to-i$ at $U=0$. Thus all the nodal spectral coefficients are encoded in one fixed trigonometric RS matrix.

For the additive limit set $X_i=e^{2\pi iz_i}$ and $C_{ii}=p_i$,
$C_{ij}=2\pi i\nu/(X_i/X_j-1)$ for $i\ne j$. Put $s=2\pi i\nu U/(U-1)$ and $D=\operatorname{diag}(X_i)$.
Let $J_N$ be the $N\times N$ matrix with every entry equal to one, and let $I_N$ be the identity matrix. Then
\[
 L^C_0(u)+sI_N=C+sJ_N,\qquad
 C+2\pi i\nu J_N=DCD^{-1}+2\pi i\nu I_N .
\]
\begin{proposition}
For pairwise distinct multiplicative positions $X_i$ and $U\ne1$,
let $Y(a)=\det(aI_N-C)$. The nodal elliptic Calogero-Moser pencil is
\[
 \det(aI_N-L^C_0(u)-sI_N)=\frac{Y(a)-U Y(a-2\pi i\nu)}{1-U}.
\]
\end{proposition}
\begin{proof}
Since $J_N$ has rank one, $\det(aI_N-C-sJ_N)$ is
affine in $s$. At $s=0$ it equals $Y(a)$ and at $s=2\pi i\nu$ it
equals $Y(a-2\pi i\nu)$ by the diagonal conjugation above.
Interpolation gives the formula. The zero-coupling case follows by
continuity.
\end{proof}
In rank two the polynomial is
$Y(a)=(a-p_1)(a-p_2)-C_{12}C_{21}$. The two interpolation identities
retain the spectral parameter at the nodal limit.

\subsubsection{Identifying the two endpoint matrices with the canonical Zoo}
Let $w_i=\prod_{j\ne i}(X_i-X_j)$ and $W=\operatorname{diag}(w_i)$. In oval~5 put $q=t^{-1}$, $\xi_i=X_i$ and $p_i^{(5)}=t^{1-N/2}Y_i$, using the chosen additive lift of $\eta$. The interpolation matrix $L_5$ of Section~\ref{sec:oval5} satisfies
\[
 L^R_0\big|_{U=0}=W L_5^{\mathsf T}W^{-1}.
\]
Indeed expanding $\cot\pi(v)-i=2i/(e^{2\pi i v}-1)$ and the sine product $A_j$ gives the $(i,j)$ entry $t^{1-N/2}Y_j\prod_{k\ne i}(tX_j-X_k)/w_j$. This equals $w_i (L_5)_{ji}/w_j$ by cardinal interpolation. The characteristic polynomial of the source fixes the lower site polynomial on this slice.

For the CM endpoint set $c=2\pi i\nu$, $\xi_i=X_i$, and $p_i^{(8)}=p_i+c X_i\sum_{j\ne i}(X_i-X_j)^{-1}$. Then
\[
 C=(W^{-1}L_8W)^{\mathsf T},\qquad
 L_8=\operatorname{diag}(p_i^{(8)})-c\operatorname{diag}(X_i)D(X).
\]
Comparing the off-diagonal entries uses $D(X)_{ji}=w_j/[(X_j-X_i)w_i]$; the diagonal shift is precisely the derivative of the cardinal polynomial at its own node. The two formulas supply explicit changes of momentum and matrix gauge for the edges $3\to5$ and $6\to8$.

\subsubsection{Specialization of the transport eigenlines}
On the $N!$-dimensional one-of-each-color sector put $A_i(Q,\epsilon)=(\widetilde Y_i(Q,\epsilon)-I)/\epsilon$, using the same reflected auxiliary positions and site gauge. The common pole of $\Phi(v,\eta)$ at $\eta=0$ cancels in each crossing; the crosses approach identity and the quotient defining $A_i$ is holomorphic jointly on a small bidisc. The $A_i$ commute there by continuation from the generic elliptic model. At $\epsilon=0$ they are precisely the exchange operators $B_i(Q)$. At $Q=0$ their entries use $\Phi_0$. Choose $c_i$ so that $A=\sum c_iB_i(0)$ has simple spectrum. Such choices and source tuples exist: scale distinct $h_a$ by a common large parameter and choose $c_i$ to separate all permuted diagonal tuples. For a contour enclosing one eigenvalue only, its spectral projector is
\[
 \frac1{2\pi i}\oint (wI-\sum c_iA_i(Q,\epsilon))^{-1}\,dw .
\]
It has rank one, is holomorphic after shrinking the bidisc, and commutes with all the $A_i$. Its restriction to either coordinate axis therefore limits to the same line at the origin. This proves the square for the finite transport eigenlines at regular simple spectrum. It leaves a precise representation-theoretic question at the edge: which auxiliary-space XXX or XXZ Baxter operator, with which prescribed boundary, acts on these same lines?

\subsubsection{The nodal one-point spectral equation}
For the ordered Fourier spectral equation of this oval, only
$l=0,-1$ contribute to the constant term in $\mathfrak q$.
At fixed mass parameter $n$ these two terms give
\[
 \mathcal Y(w-\hbar n)\Psi(w)-\mathcal Y(w)\Psi(w+\hbar)=0 .
\]
This operator uses two consecutive shifts. A generic XXX Baxter operator uses three consecutive shifts. Conjugation by a nowhere-vanishing scalar multiplies each shift coefficient by a nonzero ratio and a common translation shifts all indices by the same integer. The widths therefore cannot agree by these operations. Constructing an integral transform, taking a different scaled limit, or specifying a degenerate boundary at which one extreme coefficient vanishes would give a different comparison. The fixed-coupling obstruction is compatible with the two-parameter result for the finite exchange sector \cite{GN,Limit}.

\subsection{The quantum elliptic Calogero-Moser spectrum}
\label{sec:quantum-6}
Let $z_1,\ldots,z_N$ be additive particle coordinates,
$D_i=\hbar\partial_{z_i}$, and let $\wp$ have periods $1,\tau$.
Write $G=g(g-\hbar)$ for the quantum coupling. In Schr\"odinger
normalization the energy operator is
\begin{equation}
 \mathsf H=-\tfrac12\sum_iD_i^2+
      G\sum_{i<j}\wp(z_i-z_j\mid\tau).
 \label{eq:quantum-ecm-H}
\end{equation}
Olshanetsky and Perelomov proved that the quantum integrals introduced
by Calogero and collaborators commute with one another
\cite{HistOPQuantum}. In type~$A$ one can write all the higher
integrals in the same coordinates.
For $S\subset\{1,\ldots,N\}$ let $M$ run through the matchings of $S$,
including the empty matching. Write $V(M)$ for the union of its pairs. Set
\begin{equation}
 \mathsf I_r=\sum_{|S|=r}\ \sum_{M}
   \prod_{\{i,j\}\in M}G\wp(z_i-z_j)
   \prod_{k\in S\setminus V(M)}D_k .
 \label{eq:quantum-ecm-family}
\end{equation}
Derivatives in a summand act only in coordinates disjoint from its
potential factors. The principal symbols are the elementary symmetric
polynomials in the cotangent variables (with $D_i$ as momenta);
the operators commute by the type-$A$ elliptic integrability theorem
\cite[\S3]{QEllOshima}. In particular $\mathsf I_1=\sum D_i$,
$\mathsf I_2=\sum_{i<j}(D_iD_j+G\wp(z_i-z_j))$ and
$\mathsf H=\mathsf I_2-\mathsf I_1^2/2$. If
$\mathsf I_r\Psi=c_r\Psi$, the energy in
\eqref{eq:quantum-ecm-H} is $c_2-c_1^2/2$. Prescribing a permutation
symmetry, collision exponent and period characters selects a class of
local Bloch solutions over the complex parameter space.

\subsubsection{The Jack deformation at fixed elliptic parameter}
Set $p=e^{2\pi i\tau}$, $k=g/\hbar$ and $X_i=e^{2\pi i z_i}$.
Choose a local branch of the collision factor
$J_0(z)=\prod_{i<j}\sin^k(\pi(z_i-z_j))$ and put
$\rho_i=k(N+1-2i)/2$. Starting with a dominant integral weight
$\lambda$ in the symmetric Laurent sector, seek an eigenpair
\[
 \Psi_\lambda=J_0\left(P_\lambda^{(1/k)}(X)+
                  \sum_{j\ge1}p^jF_{\lambda,j}(X)\right),\qquad
 E_\lambda(p)=E_\lambda(0)+\sum_{j\ge1}p^j\varepsilon_{\lambda,j}.
\]
The leading polynomial is the monic Jack polynomial. In the
normalization of \eqref{eq:quantum-ecm-H} the leading energy is
\[
 E_\lambda(0)=2\pi^2\hbar^2\sum_i(\lambda_i+\rho_i)^2
              -\frac{\pi^2}{3}g(g-\hbar)\binom N2 .
\]
Indeed, $\wp(z\mid\tau)=\pi^2\csc^2(\pi z)-\pi^2/3+O(p)$.
After removing the constant for each pair, conjugation by $J_0$
gives the trigonometric Jack operator. At each positive order the
Fourier coefficient of the remaining potential has finite Laurent
support in the ratios $X_i/X_j$. Multiplying by the lower-order
waves therefore gives finite linear equations in the Jack basis.
On an isolated nonresonant branch these determine the energy and,
after scalar normalization, the wave \cite{QEllLang}. When the
energy is degenerate one must diagonalize on its eigenspace,
using the joint integrals \eqref{eq:quantum-ecm-family} when they
separate the branches.

\subsubsection{The relative Hamiltonian and the Lam\'e spectral curve}
One can see the quantum correction $g(g-\hbar)$ already in the
two-particle difference equation. In odd-theta gauge take the
zero-center-of-mass operator
\[
 (L_\delta f)(z)=
 \frac{\vartheta(z+\beta\delta)}{\vartheta(z)}f(z+\delta)
 +\frac{\vartheta(z-\beta\delta)}{\vartheta(z)}f(z-\delta),
 \qquad \beta=g/\hbar .
\]
This is the rank-two eRS operator with
$q_s=e^{2\pi i\delta}$ and $t=e^{2\pi i\beta\delta}$ after removing the
common scalar $t^{1/2}$ in \eqref{eq:quantum-ers-family}. Thus on
functions of $z=z_1-z_2$ we use $L_\delta=t^{-1/2}\mathsf D_1$,
with $\vartheta=\theta_1(\,\cdot\,\mid\tau)$. Write
$B=(\log\vartheta)'$. Expanding both shifts, the first derivative in
the coefficient of $\delta^2$ is $2\beta B\partial_z$. Conjugation by
$\vartheta^\beta$ removes it, giving locally away from collisions
\[
 \vartheta^\beta L_\delta\vartheta^{-\beta}
   =2+\delta^2\bigl[\partial_z^2+\beta(\beta-1)B'(z)\bigr]
         +O(\delta^4).
\]
Put $\eta_1(\tau)=\zeta(1/2)$ in the lattice with periods $1,\tau$.
Since $B'=-\wp-2\eta_1$, the rescaled operator has the limit
\[
 -\hbar^2\lim_{\delta\to0}
   \frac{\vartheta^\beta L_\delta\vartheta^{-\beta}-2}{\delta^2}
   =\mathsf H_{\rm rel}+2g(g-\hbar)\eta_1(\tau),\qquad
 \mathsf H_{\rm rel}=-\hbar^2\partial_z^2+g(g-\hbar)\wp(z\mid\tau).
\]
Consequently one subtracts $2g(g-\hbar)\eta_1(\tau)$ from the
rescaled centered energy to recover the relative energy in
\eqref{eq:quantum-ecm-H}.

For $N=2$, set $R=(z_1+z_2)/2$ and $z=z_1-z_2$. Removing the factor
$e^{iKR/\hbar}$ subtracts $K^2/4$ from the total energy. For
$g=(m+1)\hbar$ the reduced equation divided by $\hbar^2$ is the
one-point Lam\'e oper of this section. The case $m=1$ makes the period
data and the stationary energy explicit. For $a\notin\mathbb Z+\tau\mathbb Z$,
put
\[
 f_a(z)=\frac{\sigma(z-a)}{\sigma(z)}e^{z\zeta(a)},\qquad
 \mathsf H_{\mathrm{rel}} f_a=-\hbar^2\wp(a)f_a .
\]
Indeed $f_a'/f_a=\zeta(z-a)-\zeta(z)+\zeta(a)$. The Weierstrass addition
formula gives $f_a''/f_a=2\wp(z)+\wp(a)$. For $w=1,\tau$,
quasiperiodicity of $\sigma$ gives
\[
 \frac{f_a(z+w)}{f_a(z)}
   =\exp\bigl(w\zeta(a)-2a\zeta(w/2)\bigr).
\]
Thus the choice of $a$ determines both Bloch characters and the energy.
In the integer-coupling calculation of \cite{StandaloneECM} the cancellation
of apparent poles generalizes this computation to higher-degree Hermite
divisors. For higher particle rank the scalar quantum spectral curve in a
single spectral coordinate and the joint eigenvalue system
\eqref{eq:quantum-ecm-family} in $N$ coordinates play different roles
\cite{GN,StandaloneECM}.

More generally, at $g=(m+1)\hbar$, $m\in\mathbb Z_{\ge0}$,
set $E=E_{\rm rel}/\hbar^2$. At generic elliptic modulus the
Lam\'e spectral curve has an affine model $Y^2=Q_{2m+1}(E)$ with
$Q_{2m+1}$ a polynomial of degree $2m+1$, up to scaling of $Y$.
At its finite branch energies there are Lam\'e polynomial solutions
on the algebraic cover of the $\wp(z)$-line, including the required
half-period factors \cite{MaierLame}. For $m=1$, $E=-\wp(a)$ and
$Y=\wp'(a)$ give
\[
 Y^2=4(-E)^3-g_2(-E)-g_3 .
\]
At a nonzero half-period $\omega_i$ the energy is $-e_i$,
$e_i=\wp(\omega_i)$, and a wave is locally proportional to
$\sqrt{\wp(z)-e_i}$. This wave behaves as $z^{-1}$ at a collision.
The Jack sector at $g=2\hbar$ instead selects exponent $2$.
Thus the branch energies and the regular Jack deformation solve
different collision problems for the same operator. In higher rank
the generalized Lam\'e theorem gives algebraic integrability at
integral multiplicities and Bloch eigenfunctions on a spectral
variety \cite{GeneralLame}.

\subsubsection{The affine Laumon equation}
There is a precise geometric eigenfunction statement on the affine Laumon
diagonal, with an additional derivative in the elliptic parameter. We give the
normalization because it explains which energy is computed by the
cohomological integral in the Tokyo review \cite{IntroReview}. Use cyclic
variables $y_{i+N}=y_i$ and $d_i=y_i\partial_{y_i}$.
Let $\alpha=(i,j)$ range over $i<j$ modulo simultaneous translation by
$N$, and put $y_\alpha=\prod_{h=i}^{j-1}y_h$,
$\Delta_{\!A}=\prod_\alpha(1-y_\alpha)$.
With one rotation weight scaled to $1$ and the other denoted $\kappa$,
let $\ell=(\ell_1,\ldots,\ell_N)$ record the degrees of an affine quasiflag and form the localized equivariant integral
\[
 Z_m=\sum_{\ell\ge0}\mathbf y^{\ell}
     \int_{\mathcal L_{\ell}}c(T\mathcal L_{\ell},2m),
 \qquad
 Y_m=\mathbf y^{\mathbf b}\Delta_{\!A}^{\,m+1} Z_m .
\]
Here $c(T,2m)$ is the equivariant Chern polynomial in Negu\c{t}'s
convention. In terms of the framing weights $a_i$ and
$\bar a=N^{-1}\sum_i a_i$, the exponents satisfy
$b_i-b_{i-1}=a_i-\bar a+\kappa(i-(N+1)/2)/N$. For generic parameters
Negu\c{t}'s theorem gives the formal solution with leading monomial
$\mathbf y^{\mathbf b}$ to
\begin{equation}
 \left[\sum_i d_i(d_i-d_{i-1}+\kappa/N)
 +\sum_\alpha\frac{m(m+1)}{(1-y_\alpha)(1-y_\alpha^{-1})}\right]Y_m
 =\left[\sum_i b_i(b_i-b_{i-1}+\kappa/N)\right]Y_m .
 \label{eq:quantum-ecm-laumon}
\end{equation}
This is the non-stationary affine Calogero-Moser equation
\cite[Thm.~1.5]{QEllNegut}. Indeed $p=\prod_i y_i$ is the winding
variable, and simultaneous scaling of the $y_i$ gives
$N^{-1}\sum_i d_i=p\partial_p$ at fixed $y_i/p^{1/N}$. An eigenfunction
of the fixed-$\tau$ particle Hamiltonian requires control of the
stationary specialization and its scalar normalization. The spectral
parameter $a$ in the two-particle Bloch calculation gives an example at fixed elliptic parameter where this energy can be read directly from the oper.

\input{sections/rep-6}

\input{sections/rep-46-global}
\input{sections/rep-46-factorization}
\input{sections/rep-46-chamber}
\input{sections/rep-46-walls}
\input{sections/rep-46-alcoves}
\input{sections/rep-46-universal}
\input{sections/rep-46-hopf}
\input{sections/rep-46-collisions}
\input{sections/rep-daha-6}

%% file: sections/rep-6.tex
\subsection{Elliptic Dunkl operators, permutation transport and the spherical algebra}
\label{rep:6}
There are two ways to use an elliptic Dunkl operator in this problem.
At a generic point of the Picard variety we can write its eigenvalue
equations as a flat system of rank $N!$. In the limit toward the trivial
line the individual operators have poles. Taking suitable invariant
combinations before passing to the limit gives the scalar quantum
Hamiltonians. The distinction explains how the same Kronecker section
enters \eqref{eq:ecm-color-exchange} and \eqref{eq:quantum-ecm-H}.

\subsubsection{The flat line and the exchange of colors}
Work first on $\mathcal E_\tau^N$ with coordinates $y_a$ and let
$s_{ab}$ act on a function by interchanging $y_a,y_b$. A frame for
a generic flat line has multipliers $1,e^{-2\pi i t_a}$ in the
$a$th variable. On the cover, sections satisfy
\[
 f(y+e_a)=f(y),\qquad
 f(y+\tau e_a)=e^{-2\pi i t_a}f(y).
\]
Allow local meromorphic sections on the complement of the diagonals.
For $t_a-t_b\notin\mathbb Z+\tau\mathbb Z$ the operators
\begin{equation}\label{rep:6-dunkl}
 \hbar\partial_{y_a}
 -\nu\sum_{b\ne a}\Phi(y_a-y_b,t_a-t_b)s_{ab}
\end{equation}
act on these sections over permutation-invariant open sets.
Indeed the multiplier of $\Phi$ in $y_a$ is
$e^{-2\pi i(t_a-t_b)}$ and that of $s_{ab}f$ is
$e^{-2\pi i t_b}$. Their product has the required multiplier.
Intrinsically the coefficient is a section of the line of maps
from the reflected flat line to the original one. Its simple residue
at the reflection divisor is one. These are the elliptic Dunkl
operators of Buchstaber, Felder and Veselov \cite{CMRBFV}.
For the intrinsic construction and commutativity see
\cite[Thm.~4.1]{CMREM} and
\cite[Example~2.3 and Proposition~2.5]{DualCMEFMV}. Cherednik's
double affine Knizhnik-Zamolodchikov construction gives a related
route to the elliptic many-body equations \cite{CMRChKZ}.

For two particles take the eigenvalues of \eqref{rep:6-dunkl} to be
$h_1,h_2$. On a small open set of ordered configurations put
$v=(f(z_1,z_2),f(z_2,z_1))^{\mathsf T}$. Differentiating the two
entries in $z_1$ uses the first and second equations respectively.
Thus
\[
 \hbar\partial_{z_1} v=
 \begin{pmatrix}
   h_1&\nu\Phi(z_1-z_2,t_1-t_2)\\
   \nu\Phi(z_1-z_2,t_2-t_1)&h_2
 \end{pmatrix}v.
\]
The coefficient is exactly $B_1$ from the two-color calculation.

\begin{proposition}\label{rep:6-unfold}
For arbitrary $N$ the joint eigenvalue equations of
\eqref{rep:6-dunkl} with eigenvalues $h_a$ unfold over a free
permutation orbit to
\begin{equation}\label{rep:6-connection}
 \hbar\partial_{z_i}v=B_i(z)v,\qquad
 v_\pi(z)=f\bigl(z_{\pi^{-1}(1)},\ldots,z_{\pi^{-1}(N)}\bigr),
\end{equation}
where the $B_i$ are precisely the Kronecker permutation Hamiltonians
\eqref{eq:ecm-color-exchange}. With the indicated bundle multipliers
this is a flat connection for $\hbar\ne0$.
\end{proposition}
\begin{proof}
In the component $\pi$ use the equation for $a=\pi(i)$. Setting
$b=\pi(j)$ gives $y_a-y_b=z_i-z_j$. The transposition of $y_a,y_b$
takes $\pi$ to $\pi\circ(ij)$. These identifications are invertible
on the disjoint translates of a sufficiently small open set.
For flatness, the $B_i$ commute at each point and
$\partial_{z_i}B_j=\partial_{z_j}B_i$. In the derivative identity
only the common transposition contributes. Its two coefficients
are opposite by $\Phi(-v,-u)=-\Phi(v,u)$ and depend only on
$z_i-z_j$.
\end{proof}

There are two different spectral operations here. At fixed $z$,
simultaneous diagonalization of the matrices $B_i$ produces the
particle momenta. Varying $z$ and continuing a horizontal vector
of \eqref{rep:6-connection} gives braid group monodromy. A joint
eigenvector at a single configuration is initial data for parallel
transport and need not remain in the moving eigenline.

\subsubsection{The Hecke relation on horizontal sections}
Near $z_i=z_j$ the singular part of the connection one-form on the
right of \eqref{rep:6-connection}, after division by $\hbar$, is
\[
 \frac{\nu}{\hbar}P_{ij}\,d\log(z_i-z_j),\qquad
 (P_{ij}v)_\pi=v_{\pi\circ(ij)} .
\]
For generic residue a positive half-turn followed by the permutation
identification is locally conjugate to
$P_{ij}\exp(\pi i\nu P_{ij}/\hbar)$. Indeed the regular singular
system on a transverse disc has a normalized holomorphic reduction
to its residue when the eigenvalue differences are nonintegral.
Uniqueness of this reduction makes it equivariant under exchange of
the two sheets. The local braid generator $T_{ij}$ therefore satisfies
\[
 (T_{ij}-e^{\pi i\nu/\hbar})(T_{ij}+e^{-\pi i\nu/\hbar})=0.
\]
Etingof and Ma construct the corresponding module on the direct sum
of the Weyl translates of the dual flat line. The constants $-h_a/\hbar$ are absorbed into the flat connection
on the initial line. The horizontal solution system is dual to
their monodromy representation \cite[\S\S5--6, Remark~6.2]{CMREM}. Removing the free diagonal direction and
using the coroot lattice for both periods gives the Weyl-group case
of their orbifold Hecke algebra, the DAHA at $q=1$
\cite[Examples~6.1 and~6.3]{CMREM}. Here $q$ denotes the central
DAHA parameter. The curve can have arbitrary modulus $\tau$.
The factorization statement concerns monodromy. It imposes no choice
of Bethe boundary condition on a fixed color eigenvector.

\subsubsection{The critical twist and the scalar Hamiltonians}
The finite algebra labeled $\mathrm{rat.el.DAHA}$ in the diagram
is the elliptic Cherednik sheaf for differential operators. Let $X$
be the relative torus and let $W=S_N$. One can use the quotient
$\mathcal E_\tau^N/\mathcal E_\tau$ by simultaneous translation,
with the coweight lattice in the relative directions. In this convention
we use the reflection components through the origin and set the other
multiplicities to zero, as in \cite[Example~3.6]{DualCMEFMV}. This
choice matters already for the inversion on the relative elliptic
curve in rank two. The local formulas pull back to a covering torus.
On invariant affine charts the sheaf is generated by regular functions,
the group and first-order Dunkl-Opdam operators. In a local coordinate
$u$ normal to a reflection divisor, the singular part in direction $v$
in the usual untwisted formula is
$C\,(\partial_v u)(s-1)/u$. In the modified convention of
\cite[\S6]{DualCMEFMV}, the critical scalar term adds
$C\,(\partial_v u)/u$, leaving $C\,(\partial_v u)s/u$.
We use the same multiplicity $C=-g/\hbar$ on the particle collisions.
For the filtration by differential order, the Poincar\'e-Birkhoff-Witt
theorem identifies the associated graded sheaf with the skew group
algebra of functions on the cotangent bundle, pushed to $X/W$
\cite[Thm.~2.17]{DualCMEtingof}. With $e=|W|^{-1}\sum_{w\in W}w$,
the spherical sheaf is $e\mathcal H e$.

To see the effect of regularization, put $z=y_1-y_2$, $u=t_1-t_2$,
$S=\Phi(z,u)s_{12}$ and specialize $\nu=g$. The two Dunkl operators
are $D_1-gS,D_2+gS$ with $D_i=\hbar\partial_{y_i}$. The identities
\[
 S^2=\wp(u)-\wp(z),\qquad
 (D_1-D_2)S+S(D_1-D_2)=2\hbar\partial_z\Phi(z,u)s_{12}
\]
give
\begin{align*}
 &-\tfrac12\bigl((D_1-gS)^2+(D_2+gS)^2\bigr)+g^2\wp(u)\\
 &\hspace{1cm}
 =-\tfrac12(D_1^2+D_2^2)+g^2\wp(z)
       +g\hbar\partial_z\Phi(z,u)s_{12}.
\end{align*}
The finite limit of $\partial_z\Phi(z,u)$ as $u\to0$ is
$-\wp(z)-2\eta_1(\tau)$. On symmetric functions the limiting operator
is $\mathsf H-2g\hbar\eta_1(\tau)$. This recovers the coupling
$g(g-\hbar)$ of \eqref{eq:quantum-ecm-H} directly from a reflection
and specifies the additive constant in this regularization.

The same regularization works pair by pair before spherical
restriction in arbitrary rank. It is important here to form
the square on the entire permutation orbit.

\begin{proposition}\label{prop:ecm-dunkl-square}
Let $D_i=\hbar\partial_{y_i}$, $y_{ij}=y_i-y_j$,
$t_{ij}=t_i-t_j$ and let $\mathcal D_i(t)$ be~\eqref{rep:6-dunkl}
at $\nu=g$. On the regular chart one has
\begin{align}
 -\tfrac12\sum_i\mathcal D_i(t)^2+g^2\sum_{i<j}\wp(t_{ij})
 &=-\tfrac12\sum_i D_i^2+g^2\sum_{i<j}\wp(y_{ij})\nonumber\\
 &\quad+g\hbar\sum_{i<j}
        (\partial_1\Phi)(y_{ij},t_{ij})s_{ij}.
 \label{eq:ecm-ordered-square}
\end{align}
In the limit $t\to0$ the spherical restriction is
$\mathsf H-2g\hbar\binom N2\eta_1(\tau)$.
\end{proposition}
\begin{proof}
All terms with at most two indices occur in the calculation above.
For three different indices $i,j,l$ put $x=y_{ij}$, $y=y_{jl}$,
$u=t_{ij}$, $v=t_{jl}$. Collect the three products of reflections
that induce the cycle $s_{ij}s_{il}$. Since a reflection permutes
the positions in the next factor while leaving the flat parameters
fixed, the sum of their coefficients after removing $g^2$ is
\[
 \Phi(x,u)\Phi(y,u+v)-\Phi(y,v)\Phi(x+y,u)
                     -\Phi(x+y,u+v)\Phi(x,-v).
\]
It vanishes by the Fay identity. Indeed as a function of $x$ the
residues at $0,-y$ cancel, and the degree-zero coefficient line
is nontrivial for generic $u$. Reversing the cycle gives the other
cancellation. There are no terms on four indices in a single square.
This proves~\eqref{eq:ecm-ordered-square} by meromorphic continuation.
The right side has a path-independent limit at the trivial line
away from the particle diagonals. Only now restrict to symmetric
germs, so every $s_{ij}$ acts by one. The two-particle derivative
limit gives the stated shift for each pair.
\end{proof}

In higher rank Etingof, Felder, Ma and Veselov substitute the commuting
elliptic Dunkl operators into classical rational Calogero-Moser
integrals whose position arguments are the coordinates near the
trivial line in the Picard variety. The rational terms cancel the
poles in these coordinates. Their regularity theorem and the critical
twist theorem identify the global spherical sections with the polynomial
algebra of the resulting commuting differential operators
\cite[Thms.~3.1 and~6.1]{DualCMEFMV}. For the quadratic integral their
$C(C+1)$ becomes $g(g-\hbar)/\hbar^2$. Including the free diagonal
derivative we can take the generators of this algebra to be exactly
\eqref{eq:quantum-ecm-family}.

To compare these global sections with the particle integrals, work
in the larger algebra of permutation-invariant meromorphic scalar
differential operators on the compact particle torus. An operator
commuting with $\mathsf H$ has a leading symbol $P(z,\xi)$
satisfying $\sum_i\xi_i\partial_{z_i}P=0$. At a generic point of a
hypothetical polar divisor $u=0$, the highest pole in this equation
has coefficient proportional to
$(\sum_i\xi_i\partial_{z_i}u)$ times the leading polar polynomial.
Their product cannot vanish identically. Hence $P$ is regular and has
constant coefficients by compactness. The elementary symmetric symbols
of the $\mathsf I_r$ generate all such invariant symbols. Subtracting
a polynomial in these operators lowers the order. The same induction
works with the spherical generators, since they commute with the same
Hamiltonian and have generating symbols. This proves equality of the
two algebras without choosing lower-order normalizations of the higher
integrals. On the relative torus one omits the free generator
$\mathsf I_1$.

\subsubsection{Transfer of the corrected coordinates}
\label{rep:46-opposite}
There is a larger algebra on the multiplicative cover, where Laurent
multiplication is available. We now identify its opposite action
at oval~4. Use the label coordinates of
Section~\ref{sec:oval-four-joint-wave}, with $k=g/h$,
$Y_i=e^{-ha_i}$, $hE_i=hY_i\partial_{Y_i}=-\partial_{a_i}$.
Take $e^{2\pi i\tau}=\omega$ and set $T_\omega(x)=x b_\omega(x)$,
$L_\omega=T_\omega'/T_\omega$. Then
$L_\omega'=-\wp+T_\omega'''(0)/3$ for the lattice in
Section~\ref{sec:mirror-ecm-heat}. For each $r$-element subset $S$
let $M$ run through its matchings, including the empty one, and
write $V(M)$ for the paired vertices. In these units define
\begin{equation}\label{rep:46-matching}
 \mathsf I_r(\omega)=\sum_{|S|=r}\ \sum_{M}
  \prod_{\{i,j\}\in M}\bigl(-k(k-1)L_\omega'(a_i-a_j)\bigr)
  \prod_{\ell\in S\setminus V(M)}h E_\ell .
\end{equation}
These are \eqref{eq:quantum-ecm-family} in the rescaled coordinates,
with coupling ratio $k$ and a constant subtracted from each
Weierstrass function. The change is triangular. After choosing the
constant pairs one sums the matchings on the remaining vertices.
For example
\[
 \mathsf I_2(\omega)-\mathsf I_2(0)
  =g(g-h)\sum_{i<j}\sum_{m>0}\frac{m\omega^m}{1-\omega^m}
    \big((Y_i/Y_j)^m+(Y_j/Y_i)^m\big).
\]

\begin{theorem}\label{rep:46-transfer}
The spherical algebra~\eqref{rep:46-image} is opposite to the
$\omega$-adically closed algebra generated by symmetric Laurent
multiplication and the differential operators~\eqref{rep:46-matching}
in every rank.
For the kernel $\Psi_{N,\omega}=|\Delta(A)|^k F_{N,\omega}(A;c)$
of \eqref{rep:46-Wkernel} one has
\begin{equation}\label{rep:46-paired}
 H_j\Psi_{N,\omega}=m_j(Y)\Psi_{N,\omega},\qquad
 \overline B_r\Psi_{N,\omega}=\mathsf I_r(\omega)\Psi_{N,\omega}.
\end{equation}
The action identities hold formally at generic parameters. The kernel
identities are coefficientwise for strictly ordered labels and
$h,k>0$ as in Theorem~\ref{thm:oval-four-joint-wave}.
\end{theorem}

\begin{proof}
First take $\omega=0$. In the gauge
$J_0=\prod_{i<j}T_0(a_i-a_j)^k$ the anti-involution of
Proposition~\ref{low:kernel} pairs $\mathcal R_N(f)$ with multiplication
by $f(Y)$ and $M_r$ with
\[
 J_0 e_r\big(h(\mathsf Z-\gamma)\big) J_0^{-1},
 \qquad \gamma=k(N-1)/2 ,
\]
using \eqref{low:trig} on symmetric functions. The latter operator
equals $\mathsf I_r(0)$. Indeed \eqref{low:square} gives the same
quadratic Hamiltonian $\mathsf I_2(0)-\mathsf I_1^2/2$ in this gauge.
Both families have chamber constant term $e_r(hE)$. To see this,
expand the rational coefficients for $Y_1\gg\cdots\gg Y_N$ after
moving the permutations to the right. They involve only nonnegative
powers of the successive ratios $Y_{i+1}/Y_i$. Before conjugation,
the leading monomial of each Jack polynomial gives the character
$e_r(h(\lambda+\rho))$ by Section~\ref{low:8}. The partitions are
Zariski dense, so the constant term as a polynomial in $E$ is
$e_r(h(E+\rho))$. Conjugation subtracts the constant logarithmic
derivatives of $J_0$, namely $\rho_i=k(N+1-2i)/2$. For the matching
family all potential terms have zero constant term. This computation
compares rational differential operators, independently of the
real chamber used for the integral. The difference commutes with the quadratic
operator. Its top symbol $a$ satisfies $\sum_i\xi_i E_i a=0$.
At each nonzero Laurent exponent $\alpha$ this says
$(\alpha\cdot\xi)a_\alpha=0$. The constant coefficient vanishes
as well. Induction on differential order proves equality.
The Laurent polynomial realization uses the inverse gauge on the
integrals and is faithful by the invariant principal symbols.

To check that this pairing acts through the actual kernel
$\Psi_{N,0}$, the multiplier equations of
Theorem~\ref{thm:oval-four-joint-wave} and the quadratic equation of
Theorem~\ref{thm:mirror-ecm-heat} suffice. Indeed repeated commutation
with the quadratic element starting from $p_m$ gives nonzero
multiples of $\sum_i\mathsf U_i^m w_i^a$ in PBW symbols for all
$m\ne0$ and $a\ge0$. Commuting the elements of degree $a+1$ with
$p_{-m}$ then gives the pure power sums in $w$. These symbols
generate by the distinct-index argument in
Proposition~\ref{low:kernel}. Since the two sets of variables are
independent, transferring products through the kernel reverses their
order.

Each double commutator in \eqref{rep:46-correction} survives this
reversal with positive sign. On the differential side replace
$\mathcal R_N(p_m)$ by multiplication by $p_m(Y)$. On two distinct
derivatives $hE_i,hE_j$ the double commutator inserts
\[
 -h^2m^2\big((Y_i/Y_j)^m+(Y_j/Y_i)^m\big).
\]
All other matched pairs are multipliers and the next application can
use only the remaining derivatives. The factorial in the exponential
counts each choice of new pairs once. The Fourier expansion above
gives $\exp(\mathcal T)\mathsf I_r(0)=\mathsf I_r(\omega)$ with
this differential interpretation of $\mathcal T$. Conjugate on the
shift side by $W_N$ and use \eqref{rep:46-Wkernel} and
\eqref{rep:46-B}. This proves \eqref{rep:46-paired}.
The reductions generate the spherical algebra, so the formal
generators on both sides suffice by successive lifting.
\end{proof}

Equivalently, $B_r^{\rm add}(s)$ transfers to $\mathsf I_r(\omega)$
on $D_s(Y)\Psi_{N,\omega}$. For the unmodified kernel
Theorem~\ref{thm:mirror-ecm-heat} gives
\begin{align}
 (\overline B_2-\overline B_1^2/2)\Psi_{N,\omega}
 &=\big(\mathsf I_2(\omega)-\mathsf I_1^2/2\big)\Psi_{N,\omega}
 \nonumber\\
 &=\big(-D_c+\kappa\omega\partial_\omega\big)\Psi_{N,\omega},
 \quad D_c=\tfrac12\sum_i c_i^2,\quad \kappa=(k-1)h^2.
 \label{rep:46-heat}
\end{align}
The last equality holds on this wave. It explains why a scalar gauge
in the labels does not generally suffice for bare multiplication by
$-D_c$. In fact, put $V_\omega=\mathsf I_2(\omega)-\mathsf I_2(0)$.
Substitution of \eqref{rep:46-Wkernel} and separation of shifts as in
Theorem~\ref{rep:46-action} give
\[
 [D_c,W_N]-\kappa\omega\partial_\omega W_N+
 W_N\mathcal R_N(V_\omega)=0 .
\]
For $j>0$ this determines the coefficient of $U^n$ in $[\omega^j]W_N$
by dividing the corresponding coefficient of $W_N\mathcal R_N(V_\omega)$
by $\kappa j+h\, n\cdot c+h^2\sum_i n_i^2/2$. For $k=1$ use
\eqref{rep:46-W} directly.

\subsubsection{The two centralizers in the differential representation}

There is a local counterpart of the mixed relations
\eqref{eq:dual-cm-mixed-law}. In the logarithmic lifts of
Section~\ref{rep:46-global} put $i'=N+1-i$ and let $D_i^x$ be the
right side of~\eqref{rep:46-anti}, with $a=i'$. These are the
opposite images of the commuting $w_i$, distinct from the
flat-parameter family $\mathcal D_i(t)$. For a local holomorphic
function $f$ the relation is
\begin{align}
 [D_i^x,f]&=h E_a f+
 g\sum_{b\ne a}
 \left([b<a]-\frac{Y_a}{Y_a-Y_b}\right)
             (s_{ab}f-f)s_{ab},\qquad E_a=Y_a\partial_{Y_a}.
 \label{eq:ecm-daha-mixed}
\end{align}
The indicator $[b<a]$ is one if $b<a$ and zero otherwise.
The relation follows by commuting $f$ through each term. On
invariant functions the reflection term vanishes. Thus the sign
of the logarithmic derivative reverses from that in
\eqref{eq:dual-cm-energy-gradient}, as required by opposite
multiplication. At a collision the numerator $s_{ab}f-f$
is divisible by $Y_a-Y_b$ in compatible lifts.

\begin{proposition}\label{prop:ecm-daha-centralizer}
Retain the center of mass. On a chart of the critical sheaf
on $\operatorname{Sym}^N E_\omega$, the centralizer of invariant
holomorphic multipliers is the order-zero crossed product. In
the spherical corner it consists of the invariant multipliers
alone. On an energy chart it suffices to commute with
$m_1,\ldots,m_N$ of~\eqref{rep:46-modes}.

On the compact particle torus fix generic parameters. In the algebra
of permutation-invariant meromorphic scalar differential operators
the centralizer of $\mathsf H$ is
$\mathbb C[\mathsf I_1,\ldots,\mathsf I_N]$.
\end{proposition}
\begin{proof}
For two particles the logarithmic gradients of $Y_1+Y_2$ and
$Y_1Y_2$ have determinant $Y_1Y_2(Y_1-Y_2)$. For arbitrary $N$
use the elementary functions of local lifts on the free locus.
Their gradients span there by the Vandermonde. If the highest
symbol of an ordered section is
$\sum_\sigma p_\sigma(Y,\xi)\sigma$, commuting with a symmetric
multiplier $f$ in order one less gives the contraction of
$\partial_\xi p_\sigma$ with the gradient of $f$ for each
$\sigma$. The symbols of positive degree therefore vanish on
the free locus and then everywhere by the sheaf PBW theorem.
All order-zero coefficients and permutations commute with $f$.
Averaging leaves the invariant coefficient alone. On a chart
of~Proposition~\ref{rep:46-abel} one may instead use the gradients
of the $m_j$, since $m_N$ supplies the product lift. This also
justifies the argument at a multiple point by restriction to the
dense free locus.

For the particle Hamiltonian apply the principal-symbol induction
following Proposition~\ref{prop:ecm-dunkl-square}. The pole argument
there gives holomorphic leading coefficients. Compactness then makes
them constant, a step that would fail on an arbitrary open chart.
\end{proof}

The two assertions concern different observables and domains.
On the lifted interlacing kernel it is multiplication by $m_j$
that corresponds to the dual energies $H_j$. The global
differential integrals $\mathsf I_r(\omega)$ correspond to the
corrected coordinates $\overline B_r$.

\subsubsection{Varying the number of particles}
\begin{corollary}\label{rep:46-stable}
The unextended stable spherical algebra $\mathbf{SH}[[\omega]]$ of
Schiffmann and Vasserot, after scalar extension to $\mathbb C(h,g)$,
acts jointly faithfully in the family of ranks at oval~4 and with
opposite multiplication at oval~6. The two commuting families in
\eqref{rep:46-paired} admit lifts independent of rank, with each
degree of a coordinate operator taken in ranks containing it.
\end{corollary}
\begin{proof}
In \cite[(1.2)--(1.5)]{Oval7SV} take $\kappa=g/h$,
$X_i=\mathsf U_i$, $y_i=-w_i/h$. The relations become
\eqref{low:graded}. By \cite[Definition~1.25, (1.65) and
Proposition~1.26]{Oval7SV} the maps $\mathbf{SH}\to\mathscr S_N$
are surjective with zero joint kernel. The rank element $D_{0,0}$
specializes to $N$, independently of our elliptic parameter.
Coefficientwise completion and the faithful changes of realization
preserve these assertions.

Use $p_{\pm m}=D_{\pm m,0}$ in the stable algebra. The series
\[
 \frac{F(z)}{[z^0]F(z)},\qquad
 F(z)=\exp\left[-\sum_{m>0}
   \frac{z^m p_m+\omega^m z^{-m}p_{-m}}{m(1-\omega^m)}\right]
\]
lifts \eqref{rep:46-modes} by the theta product. Each fixed
bidegree in $z,\omega$ is finite. To lift $e_r(w)$ use Newton's
identities and \cite[(1.31)--(1.33)]{Oval7SV}. The Bernoulli
generators $D_{0,l}$ are triangular in the power sums of
$y_i-N\kappa$ with leading coefficient $1/l$. The constant terms
are polynomial in $N$ by summation of powers, so $D_{0,0}$ supplies
the required shift and scalars. Apply $\exp(\mathcal T)$ with the
stable $p_{\pm m}$ to this lift of $e_r(w)$, as in
\eqref{rep:46-correction}. Within each family commutativity follows
by joint faithfulness. The inverse determinant is taken after fixing
$N$.
\end{proof}
The Laurent multipliers in this construction are defined on the
multiplicative cover. To pass to the elliptic curve we must give
the changes of coordinates on overlaps. We do so at each fixed
rank, retaining the center of mass.

%% file: sections/rep-46-global.tex
\subsection{The elliptic algebra in the two polarizations}
\label{rep:46-global}
The spectral parameters of oval~4 are positions at oval~6.
This suggests using the same elliptic curve for both algebras.
Two questions arise. How do the dual Hamiltonians change when
we change the lifts of the points? Which ordered generators
extend through collisions? We answer these questions on
\[
 E_\omega=\mathbb C^\times/\omega^{\mathbb Z},\qquad
 X=\operatorname{Sym}^N E_\omega,\qquad 0<|\omega|<1 .
\]
We retain simultaneous translation. Write $\mathcal H$ for
the ordered critical Cherednik sheaf of Section~\ref{rep:6},
now on the quotient of the full product, and $e\mathcal H e$
for its spherical part. The differential scale is $h$ and the
multiplicity in the modified convention is $-g/h$.
We construct the dual sheaf in local graded Cherednik coordinates.
We will also give its action by fractions of difference operators
over the Tate curve and check both periods directly on the
particle equations.

\subsubsection{Two particles and the determinant lift}
Let $d_Y$ and $m_j$ be as in~\eqref{rep:46-modes}. In rank two
write $P=Y_1Y_2$. The first two coordinates are $m_1,P$.
Replacing $Y_1$ by $\omega Y_1$ gives
\begin{equation}\label{rep:46-two-deck}
             (m_1,P)\longmapsto(P/m_1,\omega P).
\end{equation}
Indeed this replacement multiplies the theta product by
$(-zY_1)^{-1}$. The new normalizing coefficient is the previous
first coefficient divided by $Y_1$. Thus on the overlap where
both the old constant coefficient and the old first coefficient
are nonzero, the dual change is
$(H_1,H_2)\mapsto(H_2 H_1^{-1},\omega H_2)$. The inverse is
taken in the localization at $H_1$. In particular there is no
global choice of the first normalized energy as a scalar on $X$.
For fixed determinant lift the two homogeneous coefficients give
the projective line of divisors of degree two.

In any rank, for $\ell\in\mathbb Z^N$ put
$l=\sum_i\ell_i$, $P=\prod_iY_i$, and use $d(\ell)=
\sum_i\ell_i(\ell_i-1)/2$ as in the particle current. Then
\begin{align}
 d_{\omega^\ell Y}(z)
   &=(-z)^{-l}\omega^{-d(\ell)}Y^{-\ell}d_Y(z),\nonumber\\
 m_{j+N}(Y)&=\omega^j P m_j(Y),&
 m_j(\omega^\ell Y)&=\frac{m_{j+l}(Y)}{m_l(Y)} .
 \label{rep:46-deck}
\end{align}
The first line is theta quasi-periodicity. The recurrence follows
by applying it to $z\mapsto\omega z$. The last formula is a change
of affine chart, valid where the original normalizing coefficient
is nonzero and $m_l$ is a unit. Elsewhere we use homogeneous
coefficients. These lift changes concern the multipliers $H_j$.
The corrected operators $\overline B_r$ of~\eqref{rep:46-B}
correspond instead to the global differential integrals
$\mathsf I_r(\omega)$, as proved below.

\begin{proposition}\label{rep:46-abel}
Pull back the product map $X\to E_\omega$ along
$\mathbb C^\times\to E_\omega$. The result is
$\mathbb C^\times\times\mathbb P^{N-1}$ with coordinates $P$
and the projective coefficients of $(-z)^j$ in $d_Y$ for
$0\le j<N$. On the chart of nonzero constant coefficient the
coordinates are $P,m_1,\ldots,m_{N-1}$, including at multiple
points of the divisor. The remaining deck group acts
by~\eqref{rep:46-deck}.
\end{proposition}
\begin{proof}
A lift of the product can be realized by choosing lifts of the
individual points, unique up to permutations and translations
with $l=0$. These translations change the product section by
a constant. At fixed $P$ the equation
$d(\omega z)=(-z)^{-N}P^{-1}d(z)$ leaves exactly $N$ independent
Laurent coefficients. The resulting bilateral series converge
normally on compact subsets of $\mathbb C^\times$ by the quadratic
decay of the recurrence. A nonzero section has degree $N$ and
its zeros are the inverses of the points of the divisor.
Conversely the complete linear system on the elliptic curve
parametrizes exactly these effective divisors, including their
multiplicities. The quotient of two sections with the same divisor
is constant. This identifies the projective bundle and the changes
of chart.
\end{proof}

\subsubsection{Gluing the ordered generators}
Near an unordered divisor choose disjoint discs around its distinct
points and one multiplicative lift of each disc. Use the same lift
for every point in a given disc. On the ordered preimage take
the union of the permutation translates of the resulting polydisc.
Write $Y_a$ for the lifted coordinates there and $i'=N+1-i$.
Start with~\eqref{low:graded} at $d=h,c=g$, taking holomorphic
functions of $\mathsf U_i$ on this union. This extension uses
the differential and divided difference rules for commuting a
generator through a function. Equivalently one can use the
operators in~\eqref{rep:46-anti} below with reversed multiplication.
Filter by degree in $w$. A change of lift has locally constant
exponents $\ell_a$ permuted with the discs.

\begin{theorem}\label{rep:46-sheaf}
For arbitrary $N$ the following changes of local generators define
a filtered sheaf of algebras $\mathcal H_4$ on $X$:
\begin{align}
 \mathsf U'_i&=\omega^{\ell_{i'}}\mathsf U_i,\qquad S'_i=S_i,
 \nonumber\\
 w'_i&=w_i+g\sum_{j\ne i}S_{ij}
 \left(\frac{\mathsf U_i}{\mathsf U_i-\mathsf U_j}
       -\frac{\mathsf U'_i}{\mathsf U'_i-\mathsf U'_j}\right).
 \label{rep:46-chart}
\end{align}
The expression in parentheses is taken as zero when the two
exponents agree. There are filtered isomorphisms
\[
          \mathcal H_4\simeq\mathcal H^{\rm op},\qquad
          e\mathcal H_4 e\simeq(e\mathcal H e)^{\rm op},
\]
so the two actions reverse products. The ordered and spherical sheaves have
the PBW filtrations of the critical Cherednik sheaf and its
spherical part. The spherical dual sheaf is locally generated by
holomorphic functions on $X$ and the element corresponding to
$\mathsf I_2-\mathsf I_1^2/2$ for $N\ge2$.
Where the chosen normalizing coefficient is invertible the dual
$H_j$ are the local multipliers $m_j$. The corrected
coordinates $\overline B_r$ correspond to the global
$\mathsf I_r(\omega)$.
\end{theorem}
\begin{proof}
The local anti-map sends
\begin{align}
 \mathsf U_i&\longmapsto Y_{i'},\qquad S_i\longmapsto s_{N-i,N+1-i},
 \nonumber\\
 w_i&\longmapsto
 hE_a+g\sum_{b\ne a}\left([b<a]-\frac{Y_a}{Y_a-Y_b}\right)s_{ab},
 \qquad a=i',\quad E_a=Y_a\partial_{Y_a}.
 \label{rep:46-anti}
\end{align}
Here $[b<a]$ is one for $b<a$ and zero otherwise.
To obtain the formula apply the anti-involution of
Proposition~\ref{low:kernel} and the differential action
\eqref{low:trig}. Conjugate $h(\mathsf Z_a-\gamma)$ by the
trigonometric gauge $J_0$ of Theorem~\ref{rep:46-transfer}.
Its logarithmic derivative is
\[
 E_a\log J_0=k\sum_{b\ne a}
 \left(\frac{Y_a}{Y_a-Y_b}-\frac12\right).
\]
The scalar terms cancel. This gauge uses a closed, permutation-invariant
logarithmic one-form and fixes the group generators, so the
calculation requires no single-valued power of a discriminant.

With $x_a=\log Y_a$, the polar term in~\eqref{rep:46-anti} is
$-g s_{ab}/(x_a-x_b)$ along a collision. Thus the generators
differ from the local critical Dunkl-Opdam operators by regular
functions times permutations. They generate the ordered sheaf,
and PBW gives injectivity by the leading symbols $hE_a$ and
the distinct permutations \cite[Theorem~2.17]{DualCMEtingof}.
On replacing the lifts the derivative is unchanged. Subtraction
of the two reflection coefficients gives~\eqref{rep:46-chart},
with $S_{ij}$ on the left because products reverse.
Different exponents occur only between distinct discs, where
both denominators are units. The differences telescope on triple
overlaps. This proves descent through every collision stratum.

The average maps to the average. For the spherical generation
assertion, consider a divisor whose stabilizer is a product of
symmetric groups, one for each cluster of coincident points.
Use centered logarithmic coordinates $x_i$ on each cluster and
momenta $\xi_i$. The quadratic symbol is
$-\tfrac12 h^2\sum_i\xi_i^2$. Taking its Poisson bracket $q$
times with $\sum_i x_i^{p+q}$ on one cluster gives a nonzero
multiple of $\sum_i x_i^p\xi_i^q$. These mixed power sums generate
the invariant polynomial symbols, by expanding products and
subtracting terms with repeated indices. They also suffice with
holomorphic coefficients. In each momentum degree the polynomial
module is finite over the elementary symmetric functions of the
$x_i$. Passing to analytic germs gives the corresponding module
of holomorphic coefficients by finite pushforward, and averaging
commutes with this extension. Thus iterated commutators lift all
the symbols. Subtracting the leading symbol and descending in
order proves generation, also at a repeated point.

On lifted coordinates the multiplication family transforms
by~\eqref{rep:46-deck}. The coefficients $L_\omega'$ in the
matching formula~\eqref{rep:46-matching} are elliptic. In the
critical spherical sheaf the regularized integrals extend through
collisions by the construction recalled in Section~\ref{rep:6}
\cite[Theorems~3.1 and~6.1]{DualCMEFMV}.
The identification
with our particle operators on the multiplicative chart is
\eqref{rep:46-paired}. We give a faithful algebraic realization
of this identification next.
\end{proof}

\subsubsection{The action over the Tate curve}
\label{rep:46-tate}
The local description also determines actual fractions of shift
operators. Here we work algebraically over
$K((\omega))$, $K=\mathbb C(h,g)$. Let
\[
 \mathbb F_c=\operatorname{Frac}\big(K(c_1,\ldots,c_N)
                       \rtimes h\mathbb Z^N\big).
\]
The translations in this formula commute and act on coefficients
by $c_i\mapsto c_i+h$. This is an iterated skew Laurent ring,
so the indicated division ring exists. Keep the finite group
outside the fraction sign.

\begin{proposition}\label{rep:46-faithful}
On the Tate curve the algebraic ordered dual sheaf embeds on each
nonempty Zariski open set, compatibly with restrictions, in
\[
               (\mathbb F_c\rtimes S_N)((\omega)).
\]
The symmetrizer becomes $E$ of~\eqref{rep:46-ordered}. On the
uniformizing chart the same map on the spherical part gives
\begin{equation}\label{rep:46-realization}
         m_j e\longmapsto H_j E,\qquad
         e\mathsf I_r(\omega)e\longmapsto\overline B_r E ,
\end{equation}
where we use the opposite multiplication on the left and read
the scalar integrals on the spherical summand.
\end{proposition}
\begin{proof}
First work on the rational multiplicative torus over $K$.
Localizing~\eqref{rep:46-anti} at the nonzero Laurent polynomials
gives the rational differential operators crossed by $S_N$,
since one can now solve for every $E_i$. In the other realization
every nonzero Laurent polynomial $f(\mathsf U)$ becomes invertible
in $\mathbb F_c\rtimes S_N$. We include the denominator argument.

By PBW, multiplication on the left by $f(\mathsf U)$ is injective
on the graded algebra. Any element of $\mathbb F_c\rtimes S_N$
can be multiplied on the right by a single nonzero rational shift
operator to clear the denominators of the finitely many permutation
coefficients. This uses the right Ore property, taking the common
multiple after permuting the denominators back. Next one can
right multiply by a nonzero polynomial in $c$ to land in
$\rho_7(H_N^{\rm gr})$. Indeed after adjoining rational functions
of $c$, the identity
\[
 s_i=(c_i-c_{i+1}-g)^{-1}
               \big((c_i-c_{i+1})S_i-g\big)
\]
and the cyclic element give all permutations and bare shifts.
Rational functions move to the right through the $S_i$ by the
divided difference rule and through the cyclic element by
substitution. The resulting finitely many right denominators
can be cleared. Both multipliers used for clearing are units in
the target. Therefore $f(\mathsf U)$ acts injectively on the
finite-dimensional right $\mathbb F_c$-space
$\mathbb F_c\rtimes S_N$, hence invertibly. This extends the
faithful anti-map to rational differential operators with
permutations. Injectivity follows by clearing the spectral
denominators in turn.

The Tate parametrization embeds the function field of the
ordered product in $K(Y_1,\ldots,Y_N)((\omega))$
\cite[Chapter~V, \S3]{Rep46Silverman}. Concretely the first
Weierstrass coordinate has leading term $Y/(1-Y)^2$ and
all its coefficients are rational in $Y$. The second coordinate
is obtained from this one and its invariant derivative. The
independent leading coordinates give the full transcendence
degree, so the map of the integral coordinate ring is injective.
The invariant derivations become logarithmic derivatives.
Restricting a section of the critical sheaf to the generic point
is injective by PBW. Its coefficients may therefore be expanded
in the uniformizing variables. Apply the rational anti-map
coefficientwise and conjugate by $\widehat W_N$. The series have
a finite lower bound on powers of $\omega$, and each coefficient
has finite differential order. This gives the asserted embedding.
It is independent of the open set used to represent the rational
section.

The same calculation applies directly to $m_j$ on its lifted
chart, where each coefficient is symmetric Laurent. On the
spherical summand Theorems~\ref{rep:46-action}
and~\ref{rep:46-transfer} give~\eqref{rep:46-realization}.
Here the $m_j$ are ratios in a local chart. They generally
depend on the lift to the multiplicative cover. To change the lift one uses
\eqref{rep:46-deck} before expanding in the next chart.
\end{proof}
Thus global meromorphic multipliers of the compact space yield
single-valued dual observables. For example, if $uv=u'v'$ the
ratio
\[
       \frac{d_Y(u)d_Y(v)}{d_Y(u')d_Y(v')}
\]
has trivial multiplier under every change of lift. Its action
is obtained by the same ratio of the currents
$\sum_j(-z)^j H_j$ at the four arguments, for generic choices
of the denominators. The common zero mode cancels. This example
has poles. The global regular spherical sections are generated
by the differential integrals, with the free diagonal derivative
included. Indeed their invariant leading symbols have constant
coefficients by compactness and are polynomials in the elementary
symmetric symbols. Subtraction and induction on the order give
the assertion.

\subsubsection{Changes of lift on the particle equations}
\label{rep:46-periods}
There is a direct way to see the same transition without using a
skew field. In this calculation $\omega$ is a complex number with
$0<|\omega|<1$. Fix $L=\log\omega$, $s^2=\omega$ and put
$\lambda=g-h$. For $\ell\in\mathbb Z^N$ define
\begin{equation}\label{rep:46-G}
 (G_\ell f)(c)=
 \exp\left(-\frac{L}{h}
          \left(\ell\cdot c+\frac{\lambda}{2}\sum_i\ell_i^2\right)\right)
                  f(c+\lambda\ell).
\end{equation}
The quadratic term gives $G_\ell G_m=G_{\ell+m}$. Conjugation by
$G_\ell$ adds $\lambda\ell_i$ to $c_i$ and multiplies the bare
$U_i$ by $\omega^{\ell_i}$. In two particles, changing the first
lift replaces $\partial_{12}$ by
\[
       \frac{1-G_{(1,-1)}s_{12}}{c_1-c_2+\lambda}.
\]
At $c_1-c_2=-\lambda$ the reflected argument is fixed and the
exponential multiplier is one. The apparent pole cancels.

\begin{proposition}\label{rep:46-glue}
Set $U^{-\ell}=\prod_i U_i^{-\ell_i}$ and
\[
 M_\ell(c)=\omega^{-d(\ell)}
       \frac{\Delta(c-h\ell)}{\Delta(c+\lambda\ell)} .
\]
For every rank the changes of lift of the pencil and of all its
omitted columns are
\begin{align}
 G_\ell C_jG_\ell^{-1}
     &= M_\ell(c)\,U^{-\ell} C_{j+l},\nonumber\\
 G_\ell L_r(s)G_\ell^{-1}
     &=(-s)^{-l}M_\ell(c)\,U^{-\ell} L_r(s).
 \label{rep:46-pencils}
\end{align}
Consequently the normalized $H_j$ change to
$C_l^{-1}C_{j+l}$ and the $B_r^{\rm add}(s)$ are unchanged,
with the inverses taken between their corresponding spaces.
The normalized transition is $H_l^{-1}H_{j+l}$ in a common
fraction ring. The individual factors of~\eqref{rep:46-mode}
transform by replacing $U_i$ by $\omega^{\ell_i}U_i$ and
\begin{equation}\label{rep:46-affine}
 \partial_{ab}\longmapsto
 \frac{1-G_{\ell-s_{ab}\ell}s_{ab}}
      {c_a-c_b+\lambda(\ell_a-\ell_b)}
\end{equation}
with the denominator on the left. They act on the full ordered
space, with the lifted permutation action on each chart.
\end{proposition}
\begin{proof}
For an index $n$ in the conjugated sum use $p=n+\ell$.
Then
\[
 d(n)+\ell\cdot n=d(p)-d(\ell),\qquad
 c+\lambda\ell+gn=c-h\ell+gp .
\]
The second identity applies to both the Vandermonde and the
inserted $e_r$. The translation $U^{-\ell}$ acts also on the
denominator of the original pencil, giving precisely the displayed
ratio. This proves both formulas before inversion. The common
left factor cancels under left normalization. The reflection
formula follows from $s_{ab}G_\ell=G_{s_{ab}\ell}s_{ab}$.
For $d=\ell_a-\ell_b$ the multiplier of the reflected term is
$\exp(-Ld(c_a-c_b+\lambda d)/h)$. On the shifted diagonal it
is one and the argument is fixed, proving regularity on entire
functions. All transition identities compose because the
$G_\ell$ form a representation. In particular the symmetric
subspace over a translated chart is transported with its
permutations.
\end{proof}

\paragraph{A domain for the transitions.}
For $A>0$ take entire functions with finite norm
$\|f\|_A=\sup_c |f(c)|\exp(-A\sum_i|c_i|)$.
The norm of $U_i^n$ is at most $\exp(A|nh|)$ and the plain
permutations are isometries. For each divided difference the bound is two
outside $|c_i-c_j|<1$, and inside one applies the
maximum principle at fixed midpoint to the holomorphic quotient,
giving the bound $2e^{2A}$. Thus the norm of $A_a[n]$ is bounded by
\[
      (1+2e^{2A}|ng|)^{N-1}\exp(A|nh|).
\]
The theta sums converge in operator norm locally uniformly in
$z\ne0$. The ordered product identity extends to symmetric entire
inputs by interpolation at each finite order. On the symmetric
subspace $C_0=1+O(\omega)$ and $L_0(s)=1+O(s)$ in norm, so both
are invertible for sufficiently small $|\omega|$ depending on
$A,h,g,N$. For an inserted polynomial use the norm with
$A+\delta$ on the target, $\delta>0$. The alternating numerator
is entire and divisible by the Vandermonde. Successive division
by the linear factors is bounded by the same maximum principle,
and the polynomial growth in the indices is absorbed by the
theta weights. Choose the inverse of $L_0$ on this larger space.

The $G_\ell$ act on the union of the spaces of exponential type.
On a transported space use the transported norm. For example, if
$V$ is the original symmetric space then $C_l$ maps $G_\ell V$
isomorphically onto $(M_\ell U^{-\ell})^{-1}G_\ell V$ by
\eqref{rep:46-pencils}, as spaces of meromorphic functions.
All $C_{j+l}$ on that chart have the same target. The argument
makes no assertion of an inverse for every $C_l$ on one fixed
symmetric space. In the formal calculation one likewise changes
the lift in the unnormalized theta sum first. Substitution
$U_i\mapsto\omega^{\ell_i}U_i$ need not preserve an arbitrary
$\omega$-adic series.

\subsubsection{The two periods of the common equations}
On the logarithmic cover write $x_i=\log Y_i$ and $b=k-1$.
For $\ell,p\in\mathbb Z^N$ put
\begin{align*}
 a_\ell(x)&=\exp\left(-b\left(\ell\cdot x+
              l\log(-s)+L d(\ell)\right)\right),\\
 (Q_p f)(c)&=\exp(2\pi i p\cdot c/h)f(c).
\end{align*}
Here a choice of $\log(-s)$ is fixed. The first factor records the
change of $D_s$ under the second period, with a local choice of
the power in~\eqref{rep:46-correction}. Its logarithmic derivative
is independent of these constant choices. Define
\[
 \mathsf I_r^{\,s}=D_s^{-1}\mathsf I_r(\omega)D_s .
\]
Take local functions meromorphic in $x$ which, after the removal
of local poles, are holomorphic with values locally bounded in
one of the exponential type spaces above. The periods may
increase the exponential type. We use the two equations
\begin{equation}\label{rep:46-system}
 C_j f=m_j C_0 f\quad(j\in\mathbb Z),\qquad
 L_r(s)f=L_0(s)\mathsf I_r^{\,s} f\quad(1\le r\le N).
\end{equation}
Theorem~\ref{rep:46-transfer} gives them on the interlacing kernel
in its formal chamber.

\begin{corollary}\label{rep:46-two-periods}
On ordered lifts the following transitions preserve the system
of meromorphic equations~\eqref{rep:46-system}:
\[
 \begin{array}{ll}
 x\longmapsto x+2\pi i p, & f\longmapsto Q_p f,\\[2pt]
 x\longmapsto x+L\ell, & f\longmapsto a_\ell(x)^{-1}G_{-\ell} f .
 \end{array}
\]
They give an exact cocycle for arbitrary $k$, equivariant for
simultaneous permutations of the $x_i,c_i$. Thus the ordered
equations descend to the elliptic product and its quotient stack.
On $X$ one can take the invariant direct image. At collisions
the stabilizer also acts on the particle functions.
\end{corollary}
\begin{proof}
The first transition commutes with all integer shifts. For the
second, apply~\eqref{rep:46-pencils} to $G_{-\ell}f$ by moving
$G_\ell$ to the left of the equation. The new eigenvalues are
$m_{j+l}/m_l$. In the column equation the same factor occurs
on both sides, and the differential operator at $x+L\ell$ is
$a_\ell^{-1}\mathsf I_r^{\,s}(x)a_\ell$ by theta
quasi-periodicity. This explains the inverse scalar in the
transition.

The $a_\ell$ satisfy the translation law since
$d(\ell+m)=d(\ell)+d(m)+\ell\cdot m$. For the mixed periods,
\[
 Q_pG_{-\ell}=e^{2\pi i b\,p\cdot\ell}G_{-\ell}Q_p,\qquad
 a_\ell(x+2\pi i p)^{-1}=
 e^{2\pi i b\,p\cdot\ell}a_\ell(x)^{-1}.
\]
The two orders therefore agree exactly. Permutation equivariance
follows by permuting the period vectors as well.
\end{proof}

The scalar in the second transition is necessary even though it
drops out of the particle pencil. It cancels the projective
multiplier of the two translations on functions of $c$. The
corollary concerns descent of the equations. It does not determine
the monodromy of the particular interlacing integral or select a
global eigenstate. The sheaf of Theorem~\ref{rep:46-sheaf} includes
collisions. The wave equations use meromorphic coefficients, and
the individual Grekov-Zotov factors belong to the larger ordered
algebra of Theorem~\ref{rep:46-nil}. We now compare the two coproducts
in these realizations.

%% file: sections/rep-46-factorization.tex
\subsection{The elliptic coproduct and mode-dependent dilations}
\label{rep:cm-factor}
The coproduct for the elliptic Calogero-Moser pair is most easily
seen by adding two effective divisors. One has to remember which
points came from each divisor. On the ordered sheaf this gives a
matrix algebra indexed by shuffles. On the spherical sheaf the
matrix disappears. The mixed poles remain even for two particles.

\subsubsection{Two points}
Put $V_{ij}=-k(k-1)L_\omega'(a_i-a_j)$ as in
\eqref{rep:46-matching} and write
$\mathsf H=\mathsf I_2-\mathsf I_1^2/2$ in these units, with
$\mathsf I_2=0$ in rank one. On distinct points
\begin{equation}\label{rep:cm-two-sph}
 \Delta^Y_{1,1}\mathsf H
   =-\tfrac12(hE_1)^2-\tfrac12(hE_2)^2+V_{12}.
\end{equation}
At $a_1=a_2$ the last term has principal part
$k(k-1)/(a_1-a_2)^2$. No sum of the two one-particle operators
absorbs this pole. On the dual side the two single-point sections
multiply. In the normalization~\eqref{rep:46-modes} this gives
\[
 \Delta^Y_{1,1}H_1=
 \frac{\sum_{b\in\mathbb Z}\omega^{b(b-1)}Y_1^bY_2^{1-b}}
      {\sum_{b\in\mathbb Z}\omega^{b^2}(Y_1/Y_2)^b}.
\]
The denominator records a new constant coefficient after multiplication.
Even when $\omega=0$ the spectral split and the particle split of
Section~\ref{rep:cm-blocks} give different operators. Their comparison
will account for the change of frame under dilation.

\subsubsection{Factorization on the symmetric powers}
Write $X_N=\operatorname{Sym}^N E_\omega$ and let $X_\pi$ be the
product of the symmetric powers of the block sizes. On the open
set $U_\pi\subset X_\pi$ of pairwise disjoint block supports, the
addition map $q_\pi:U_\pi\to X_N$ is a local isomorphism in the
analytic topology. Points of the same block may coincide.
Write $\mathcal H_N$ for the ordered critical sheaf at oval~6
and $\mathcal H_\pi$ for the algebra on $U_\pi$ generated by
the external block operators and joint holomorphic coefficients
on the ordered block cover. Write $e_\pi$ for the product of
the group averages. Pullback below means restriction along
a local isomorphism. Functions need not be central in these algebras.

The use of matrices over a parabolic subgroup is familiar from
the completion theorem of Bezrukavnikov and Etingof for rational
Cherednik algebras \cite[Theorem~3.2]{RepCMParabolic}. We give
the elliptic restriction explicitly to fix its normalization,
its polar divisors and its behavior under repeated splits.

\begin{theorem}\label{rep:cm-geom}
For each ordered list of block sizes, there are filtered
isomorphisms on $U_\pi$
\begin{align}
 \Delta^Y_\pi:\quad q_\pi^{-1}\mathcal H_N
     &\longrightarrow \operatorname{Mat}_{r_\pi}(\mathcal H_\pi),
               \nonumber\\
 q_\pi^{-1}(e_N\mathcal H_Ne_N)
     &\longrightarrow e_\pi\mathcal H_\pi e_\pi .
 \label{rep:cm-fact}
\end{align}
The ordered coproduct for the dual sheaves is obtained by passing
to opposite algebras and transposing the matrix. Both coproducts
are coassociative on the common open sets of all refinements.
The empty divisor gives the counit. A regular section of order $d$
has a meromorphic image across the mixed collision divisor, of
pole order at most $d$ along its local resultant. At generic
coupling the spherical coproduct has no regular extension with
value~\eqref{rep:cm-two-sph} across a mixed collision.
\end{theorem}
\begin{proof}
Over a product of disjoint neighborhoods the ordered preimage
of the sum splits into $r_\pi$ sheets, one for each assignment
of letters to blocks. Let $\epsilon$ be the idempotent of the
standard sheet. In the notation of~\eqref{rep:cm-particle} take
\[
          (\Delta^Y_\pi B)_{\sigma\tau}
                       =\epsilon\sigma^{-1}B\tau\epsilon .
\]
The identity $\sum_\tau\tau\epsilon\tau^{-1}=1$ proves the product
rule. The elements $\sigma\epsilon\tau^{-1}$ are matrix units.
To identify the standard corner use~\eqref{rep:46-anti}.
A reflection involving two different blocks has regular coefficient
here and takes the sheet to a different one. Subtract these terms
using the matrix units. The remaining derivatives and reflections
are the generators in the individual blocks, with the same order
on each block. Conversely, the entries of every generator belong
to this algebra. This proves the first isomorphism even at internal
collisions. The description by sheets is independent of local lifts
by~\eqref{rep:46-chart}.

Every entry of the image of $e_N$ equals $e_\pi/r_\pi$.
For $B=e_N B e_N$ the scalar block operator is consequently
$r_\pi\epsilon B\epsilon$. This gives the second isomorphism.
A refinement assigns letters first to blocks and then to their
subblocks. The product shuffles and the successive idempotents
give exactly the entries for the refined partition. The same
holds on the spherical corner since the indices multiply.
For the dual action we use~\eqref{rep:46-anti} and reverse the
indexing of the spectral variables once, so that $\mathsf U_i$
is paired with the coordinate of the same letter in the split.

In compatible local lifts a mixed resultant has equation
\[
 \delta_\pi=\prod_{A<B}\ \prod_{i\in A,\,j\in B}(Y_i-Y_j).
\]
Here $A<B$ refers to the order of the blocks. Only pairs in a
common coordinate neighborhood matter, and the other factors
are units. This function is invariant under block permutations.
The entries of a first-order generator have at most a simple mixed
pole. Commuting a block derivative through a power of
$\delta_\pi^{-1}$ increases its pole order by at most one.
Thus multiplying by $\delta_\pi^d$ on the left clears the mixed
poles of an order $d$ word, and one multiplies on the right for
the opposite algebra. PBW supplies the bound for any section of
that order. The quadratic pole in~\eqref{rep:cm-two-sph} proves
the last assertion.
\end{proof}

\subsubsection{The Hamiltonians on two blocks}
For a block $A$ write $H_b^A$ for its normalized modes, with
$H_0^A=1$. In the following formulas we identify them with
multipliers in the lifted spectral coordinates. In particular one
can transfer the formulas back to block shift operators by
Proposition~\ref{rep:46-faithful}. The spectral coproduct is
\begin{equation}\label{rep:cm-modes}
 \Delta^Y_{A,B}H_j=
 \frac{\sum_{b\in\mathbb Z}H_b^A H_{j-b}^B}
      {\sum_{b\in\mathbb Z}H_b^A H_{-b}^B}.
\end{equation}
Indeed $d_{Y_A\cup Y_B}=d_{Y_A}d_{Y_B}$. Taking ratios only at
the end gives~\eqref{rep:cm-modes}. The sums are locally normally
convergent in the lifted variables and finite at each formal order.
The quotient requires a unit denominator. On the original formal
chart its constant term in $\omega$ is one. Analytically we use
the intersection of the two block charts with the chart where
the product section has nonzero constant coefficient.
On changing a lift use~\eqref{rep:46-deck} before taking the
ratio. This also proves associativity directly, since the
intermediate normalizations cancel.

For the other family let $\mathsf I_r^A$ denote the matching
formula~\eqref{rep:46-matching} on a set of letters $A$, with
$\mathsf I_0^A=1$ and $\mathsf I_r^A=0$ outside the range.
Then
\begin{align}
 \Delta^Y_{A,B}\mathsf I_r
   &=\sum_M\left(\prod_{\{i,j\}\in M} V_{ij}\right)
       \sum_{p+q=r-2|M|}
       \mathsf I_p^{A\setminus V(M)}
       \mathsf I_q^{B\setminus V(M)},\label{rep:cm-match}\\
 \Delta^Y_{A,B}\mathsf H
   &=\mathsf H_A+\mathsf H_B+
                       \sum_{i\in A,\,j\in B}V_{ij}. \nonumber
\end{align}
Here $M$ ranges over matchings using only pairs across the cut,
and $V(M)$ is their set of vertices. Removing these vertices
leaves two arbitrary internal matchings and the unpaired
derivatives. No derivative on a remaining vertex differentiates
a removed pair. This proves the formulas on distinct letters.
The complete sum is a section of the block spherical algebra
by Theorem~\ref{rep:cm-geom}, including at internal collisions.
It is this sum that transfers to $\Delta^Y\overline B_r$.

\subsubsection{The coproduct before fixing the rank}
\label{rep:cm-stable}
There is also a coproduct on the stable spherical algebra itself.
Use $\mathbf{SH}[[\omega]]$ of Corollary~\ref{rep:46-stable}
and the same letters for the stable lifts of the integrals.
Put $p_0=D_{0,0}$, the rank, and use the grading
$\deg p_m=m$, $\deg\mathsf I_r=0$. In a fixed total degree
complete the twofold tensor product by allowing the degree of
the first factor to tend to $-\infty$. At each power of $\omega$
allow finitely many total degrees, each with an upper bound on
the first degree. For more factors bound the partial sums of
degrees from the left. This gives coefficientwise finite products.
It corresponds to expanding the ratios $Y_j/Y_i$ for $i$ in an
earlier block and $j$ in a later one.

\begin{theorem}\label{rep:cm-stable-cop}
Over $\mathbb C(h,g)[[\omega]]$ there is a unique $\omega$-adically
continuous algebra homomorphism $\Delta$ from $\mathbf{SH}[[\omega]]$
to this completed tensor product with $p_m$ for $m\in\mathbb Z$
and $\mathsf I_1$ primitive and
\begin{equation}\label{rep:cm-stable-H}
\begin{aligned}
 \Delta\mathsf H(\omega)
  ={}&\mathsf H(\omega)\otimes1+1\otimes\mathsf H(\omega)\\
    &+g(g-h)\sum_{m>0}\frac{m}{1-\omega^m}
      \left(p_{-m}\otimes p_m+\omega^m p_m\otimes p_{-m}\right).
\end{aligned}
\end{equation}
Here $\mathsf H(\omega)=\mathsf I_2(\omega)-\mathsf I_1^2/2$.
In every pair of ranks this is the chamber expansion of the
spherical restriction~\eqref{rep:cm-fact} on the multiplicative
cover. The same map gives~\eqref{rep:cm-modes} on the dual family.
The two iterates on $\mathbf{SH}[[\omega]]$ agree in the
threefold completion. Evaluation at rank zero is a counit.
\end{theorem}
\begin{proof}
At $\omega=0$, $p_0,p_{\pm1},\mathsf I_1$ and $\mathsf H(0)$
generate. Indeed, in the identification of
Corollary~\ref{rep:46-stable} the last two are the lifts of
$\sum_i w_i$ and $-\tfrac12\sum_i w_i^2$.
For example, with $r=p_0$ and $b=k(r-1)+1/2$, subtracting
the value at $y_i=k(r-i)$ from $\sum_i(y_i^2/2-b y_i)$ gives
\[
 D_{0,2}=-\frac{\mathsf H(0)}{h^2}
       +b\frac{\mathsf I_1}{h}+\frac{bk r(r-1)}{2}
       -\frac{k^2 r(r-1)(2r-1)}{12}
\]
by \cite[(1.31)--(1.33)]{Oval7SV} with $y_i=-w_i/h$.
Thus \cite[Proposition~1.28]{Oval7SV} applies.
We use the opposite action
on differential operators in both the source and the two
factors, so the coproduct is a homomorphism in either convention.

Define the map on these generators by the stated rule at zero.
In any pair of ranks, expand the differential action under
$Y_j\mapsto tY_j$ in the second block at $t=0$. Euler derivatives
are unchanged. The coefficient of $t^b$ in total degree $d$ is
the image of bidegree $(d-b,b)$. The primitive formulas are
immediate, and the cross term of~\eqref{rep:cm-match} expands as
\[
 g(g-h)\sum_{i\in A,\,j\in B}\frac{tY_j/Y_i}{(1-tY_j/Y_i)^2}
       =g(g-h)\sum_{m>0}m t^m p_{-m}(Y_A)p_m(Y_B).
\]
Consequently every relation maps to zero after every pair
of rank evaluations, coefficient by coefficient. These tests
are jointly faithful on each algebraic tensor component. Indeed,
on the finite-dimensional spans of the factors in a tensor,
finitely many rank evaluations already separate each span by
Corollary~\ref{rep:46-stable}. Their tensor products are injective
on the tensor of the spans. In the differential realization
independence is preserved on separate variables, as can also
be seen from the coefficients of the differential monomials.
This proves existence on the whole algebra at zero. It proves
the primitive formula for all the other $p_m$ as well.

Extend this map coefficientwise in $\omega$. By the pair
expansion following~\eqref{rep:46-matching} and joint faithfulness,
\[
 \mathsf H(\omega)=\mathsf H(0)+g(g-h)
       \sum_{m>0}\frac{m\omega^m}{1-\omega^m}
                          (p_m p_{-m}-p_0).
\]
The primitive rule now gives~\eqref{rep:cm-stable-H}. It also
shows that the elliptic generators determine the map uniquely.
For three blocks either iteration gives the three quadratic
terms and one copy of the cross term for each ordered pair of
blocks in their original order.

To justify iteration, fix a word in the generators and an
$\omega$-order $b$. Fix also the placements of the primitive
and single-block terms. At a cut, sum the degrees of the blocks
to its left. A forward term $p_{-m}\otimes p_m$ decreases this
sum by $m$ at every cut separating its two blocks. A reverse
term increases it by $m$ but costs at least $\omega^m$.
Consequently the total increase at each cut is at most $b$.
If the single-block terms contribute $d$ to this sum and its
prescribed final value is $d'$, the total decrease is at most
$d+b-d'$. Every forward term crosses at least one cut, so only
finitely many choices contribute to a fixed multidegree. This
also bounds all prefix degrees from above. The intermediate
degrees are obtained by addition, so both iterations agree on
words and hence coefficientwise on $\mathbf{SH}[[\omega]]$.
We use iteration only on the image of the coproduct. Splitting
arbitrary inputs in the twofold completion would require a
separate continuity argument.

Finally, the unnormalized series $F(z)$
in Corollary~\ref{rep:46-stable} is group-like by primitivity
of the power sums. Dividing by its new zero coefficient proves
\eqref{rep:cm-modes}. For the counit send every $D_{0,l}$
including the rank, and both positive and negative generators,
to zero. This is a character by \cite[Remark~1.24 and
(1.59)--(1.64)]{Oval7SV}, since the scalar series there equals
one at rank zero. Its application to either leg retains only
degree zero in that leg and gives the identity on the generators.
\end{proof}

For comparison, Schiffmann and Vasserot give a topological
coproduct on their central extension
$\mathbf{SH}^{\mathbf c}$ \cite[Theorem~7.9]{Oval7SV}.
Here we have used the unextended algebra and the momentum in
the Schr\"odinger gauge. For example their normalization
\cite[(1.31)]{Oval7SV} gives
\[
 D_{0,1}=-\mathsf I_1/h-\tfrac{k}{2}p_0(p_0-1),\qquad
 \Delta D_{0,1}=D_{0,1}\otimes1+1\otimes D_{0,1}
                            -k p_0\otimes p_0 .
\]
The central extension formula takes $D_{0,1}$ primitive.
Keeping the rank shift explicit avoids identifying the two
formulas term by term. In~\eqref{rep:cm-stable-H} the elliptic
parameter enters through the choice of the quadratic element.
The coproduct itself is the continuous extension of the one at zero.

\subsubsection{What is held fixed under dilation?}
For $n\in\mathbb Z\setminus\{0\}$ the change
$(h,g)\mapsto(nh,ng)$ preserves $k$. At fixed $Y$ this
amounts to replacing $a_i$ by $a_i/n$ in compatible logarithms.
The map from the scaled presentation to the original one fixes
$\mathsf U_i,S_i$ and sends the scaled $w_i$ to $n w_i$.
It intertwines all changes of lift and commutes with
\eqref{rep:cm-fact}, by~\eqref{rep:46-anti}. In particular
$\mathsf I_r$ scales by $n^r$, since each matched pair contributes
$n^2$ at fixed $Y$. In the stable algebra write $\phi_n$ for
this change from parameters $(nh,ng)$ to $(h,g)$. It is defined
in every rank by the same rule since $-w_i/h$ is preserved in
the respective units. Thus
\[
 \Delta_{h,g}\phi_n=(\phi_n\otimes\phi_n)\Delta_{nh,ng}.
\]
Indeed the $p_m$ are fixed, $\mathsf I_1$ scales by $n$, and
both the quadratic term and the coefficient $g(g-h)$ in
\eqref{rep:cm-stable-H} scale by $n^2$. This includes negative
integers, since the spectral points are held fixed.

In the particle realization a further
$\delta_n$ takes $n c_i$ back to $c_i$ and sends
$\rho_7(\mathsf U_i)$ to $A_i[n]$. The same parameter change
transports $\widehat W_N(h,g)$ to $\widehat W_N(nh,ng)$ by the
recursion~\eqref{rep:46-W}, whose scalar coefficients depend
on $k$. This is a comparison of the scaled presentations.

Holding the additive labels $a_i$ fixed instead sends $Y_i$
to $Y_i^n$. On the elliptic curve this is an isogeny. Away from
pairs whose difference is a nonzero $n$-torsion point it is
locally an isomorphism on the symmetric powers. Indeed one
can choose disjoint discs at the distinct points with disjoint
image discs and take symmetric powers of the local isomorphisms.
In compatible lifts $Z_i=\omega^{m_i}Y_i^n$, the change in the coefficient of
$s_{ab}$ in the scaled derivative pulled back to $Y$ is
\[
 g\left((n-1)[b<a]+\frac{Y_a}{Y_a-Y_b}
                       -n\frac{Z_a}{Z_a-Z_b}\right).
\]
The residues at a genuine collision cancel. At a nonzero torsion
difference only the last term has a pole. Thus the isogeny
comparison requires disjointness also after taking images.
It does not implement the individual modes in one fixed
representation. We next give that comparison.

%% file: sections/rep-46-chamber.tex
\subsection{Comparing the particle and spectral coproducts}
\label{rep:cm-chamber}
A split into single points diagonalizes the spectral coordinates.
A split into single particles diagonalizes the $c_i$. To pass from
one to the other we will use one branch of the hypergeometric
function for ovals~7 and~8. The choice of branch is important
for negative modes.

\subsubsection{The first obstruction in rank two}
For $u=c_1-c_2$ the two images of the first elementary symmetric
function of the translations at $\omega=0$ are
\[
 R=\left(1+\frac gu\right)U_1+
   \left(1-\frac gu\right)U_2,\qquad U_1+U_2 .
\]
In a series $F=\sum_{j\ge0}f_j(c)(U_2/U_1)^j$ the first
coefficient of $RF=F(U_1+U_2)$ must satisfy
\begin{equation}\label{rep:cm-first}
             \frac{f_0(c_1+h,c_2)}{f_0(c_1,c_2)}
                 =\frac{u}{u+g}.
\end{equation}
When $g/h\notin\mathbb Z$ no nonzero rational function satisfies
this equation. The divisor of a rational shift quotient has
total multiplicity zero on each $h\mathbb Z$-orbit in $u$, whereas
the zero and pole on the right lie on distinct orbits.
The same obstruction holds for a rational fraction of shifts.
Expand first in $U_2$ over the skew field in $U_1$, then take
the least $U_1$ term of the leading coefficient. Comparing that
term in the intertwining equation again yields~\eqref{rep:cm-first}.
An ordered conjugacy over this field would restrict to such a
scalar conjugacy on the image of the average.
The meromorphic solution $\Gamma(u/h)/\Gamma((u+g)/h)$ suggests
the normalization in arbitrary rank.

\subsubsection{Two actions on the fully split module}
Work with meromorphic coefficients in generic $c,h,g$ and
normal order $f(c)U^\alpha$, so
$U^\alpha f(c)=f(c+h\alpha)U^\alpha$.
Let $Q_+$ be generated by $e_i-e_{i+1}$ as in
Section~\ref{sec:quantum-7}. Allow shift supports in finite
unions of translates of $-Q_+$. Products are coefficientwise
finite, and a series with invertible leading monomial and
all other exponents strictly below it is inverted by a geometric
series. Thus $U_a-U_b$ for $a\ne b$ is invertible. We use
$\omega$-series with coefficients in this ring.

Denote the singleton particle split by $\Lambda=\Delta^c_{1,\ldots,1}$.
For $B\in H_N^{\rm gr}$ at $d=h,c=g$ put
$\mathscr C(B)=\Lambda(\rho_7(B))$. For $\mathscr Y(B)$
take~\eqref{rep:46-anti}, split into singletons, transpose,
and apply the one-particle anti-map $Y_i\mapsto U_i$,
$hE_i\mapsto c_i$ to the entries. We relabel $Y_{i'}$ by $i$
throughout this calculation. Both assignments preserve products.
With $P_{ij}$ the permutation matrix acting on the left on
the shuffle labels, put
\[
 X_i=\operatorname{diag}_{\sigma}(c_{\sigma^{-1}i}),\qquad
 Z_i=\operatorname{diag}_{\sigma}(U_{\sigma^{-1}i}).
\]
In particular,
\begin{align}
 \mathscr C(w_i)&=X_i,&
 \mathscr C(S_i)&=P_{i,i+1}
       +g(X_i-X_{i+1})^{-1}(1-P_{i,i+1}),\nonumber\\
 \mathscr Y(\mathsf U_i)&=Z_i,&
 \mathscr Y(S_i)&=P_{i,i+1},\nonumber\\
 \mathscr Y(w_i)&=X_i+g\sum_{j\ne i}P_{ij}
      \left([j>i]-\frac{Z_i}{Z_i-Z_j}\right).
      \label{rep:cm-split}
\end{align}
In the last line transposition puts $P_{ij}$ on the left.
Both averages have image the line spanned over the ring on
the right by the column $\mathbf v$ of ones. On this line
write $\mathscr C_e$ and $\mathscr Y_e$ for the spherical actions.

\begin{lemma}\label{rep:cm-scalar}
There is a unique series $F_N$ with the indicated leading
coefficient intertwining the two spherical actions,
\begin{align}
 F_N&=\sum_{\mu\in Q_+} f_\mu(c)U^{-\mu},&
 f_0(c)&=\prod_{i<j}\frac{\Gamma((c_i-c_j)/h)}
                              {\Gamma((c_i-c_j+g)/h)},\nonumber\\
 \mathscr C_e(B)F_N&=F_N\mathscr Y_e(B)
                         &&(B\in eH_N^{\rm gr}e).
 \label{rep:cm-scalar-eq}
\end{align}
It is a unit, and the other coefficients are determined by
\begin{equation}\label{rep:cm-rec}
 \left(-h\,c\cdot\mu+\tfrac12h^2\|\mu\|^2\right)f_\mu
  =g(g-h)\sum_{i<j}\sum_{m\ge1}m f_{\mu-m(e_i-e_j)}
       \qquad(\mu\ne0),
\end{equation}
with zero coefficients outside $Q_+$.
\end{lemma}
\begin{proof}
Apply the gauge $J_0$ of Theorem~\ref{rep:46-transfer} to
$\Phi(c,\log Y)$ of Proposition~\ref{prop:rrs-hypergeometric-kernel}
in the chamber $Y_1\gg\cdots\gg Y_N$.
Its leading factor $Y^\rho$ removes the shift by $-\rho$ in
the Harish-Chandra expansions. For generic $c$ the exponents
$w(c/h)$ are distinct modulo $\mathbb Z^N$. Both the integral
translations in $c/h$ and the scalar differential equations
in $Y$ preserve these classes. Hence we may keep just the
branch with exponent $c/h$ in the two families of equations.
Its coefficient is generically nonzero, since the regular
solution is nonzero and is Weyl invariant in the spectral labels.

The leading terms of the minuscule equations
\eqref{low:rrsrest} give, with $\epsilon_r=e_1+\cdots+e_r$,
\[
 \prod_{i\le r<j}\left(1+\frac{g}{c_i-c_j}\right)
                  f_0(c+h\epsilon_r)=f_0(c)
                  \qquad(1\le r\le N)
\]
by \cite[Theorem~1, (3.3)]{QLowDE}. The Gamma product has
these ratios, so the change to this leading coefficient is
periodic in each $c_i$ with period $h$ and preserves both
families. The selected branch is now $F_N Y^{c/h}$, with
$Y^{c/h}=\prod_i Y_i^{c_i/h}$. The quadratic equation
for $\mathsf H$ at $\omega=0$ gives~\eqref{rep:cm-rec} by
expanding each pair potential as
$g(g-h)\sum_{m\ge1}m(Y_j/Y_i)^m$ for $i<j$.
This proves uniqueness at generic parameters.

On the free exponential, passing a differential word to the
$c$ variables reverses products and sends $Y_i$ to $U_i$
and $hE_i$ to $c_i$. This is precisely the spherical restriction
of the transposed matrix prescription, since the group average
on the differential side is the constant matrix with entries
$1/N!$. The resulting series acting on the free exponential
can be read off coefficient by coefficient. We obtain
\eqref{rep:cm-scalar-eq} for symmetric Laurent polynomials in
the $\mathsf U_i$ and symmetric polynomials in the $w_i$.
These generate by Proposition~\ref{low:kernel}. The leading
coefficient gives invertibility.
\end{proof}

\subsubsection{Lifting the scalar comparison to the ordered algebra}
\begin{theorem}\label{rep:cm-bridge}
For every $N$ there is a unique invertible matrix $K_N$ satisfying
\begin{equation}\label{rep:cm-K}
 K_N\mathscr Y(B)=\mathscr C(B)K_N,\qquad
 K_N\mathbf v=\mathbf v F_N .
\end{equation}
For the elliptic particle action~\eqref{rep:46-ordered} the
comparison is $\widehat K_N=\Lambda(\widehat W_N)K_N$.
After full refinement the comparisons for all block splits
compose independently of the order of splitting.
\end{theorem}
\begin{proof}
Write $\mathscr C(e)=\mathbf v\xi_C$ and
$\mathscr Y(e)=\mathbf v\xi_Y$, with $\xi_C\mathbf v=
\xi_Y\mathbf v=1$. All entries of $\xi_Y$ are $1/N!$, and
those of $\xi_C$ are nonzero rational functions since they
specialize to $1/N!$ at $g=0$.

In both representations $\mathbf v$ is cyclic over the right
coefficient ring and the rows $\xi_C\mathscr C(B)$, respectively
$\xi_Y\mathscr Y(B)$, separate columns. Indeed the powers
from zero to $N!-1$ of a generic linear combination of the $X_i$
give a Vandermonde matrix with distinct diagonal characters.
Use the $Z_i$ in the other representation. Their characters
commute, and each difference of two distinct characters is
a linear combination of shifts with a unique highest term,
hence a unit. For the row assertion multiply the columns of
the Vandermonde matrix by the corresponding entries of $\xi$.

Define $K_N$ by right linearity on the spanning columns,
\[
        K_N\mathscr Y(B)\mathbf v=\mathscr C(B)\mathbf v F_N .
\]
For a relation $\sum_j\mathscr Y(B_j)\mathbf v d_j=0$, pair
its proposed image with $\xi_C\mathscr C(A)$ for any $A$.
By~\eqref{rep:cm-scalar-eq} applied to $eAB_je$ the result is
\[
 F_N\xi_Y\mathscr Y(A)\sum_j\mathscr Y(B_j)\mathbf v d_j=0.
\]
Separation proves well-definedness. Interchanging the two actions
and using $F_N^{-1}$ gives the inverse. Left multiplication on
the spanning columns proves intertwining and uniqueness.
For example, the columns for $1,\mathsf U_1$ give
\begin{equation}\label{rep:cm-K2}
 K_2=
 \begin{pmatrix}F_2&U_1F_2\\F_2&U_2F_2\end{pmatrix}
 \begin{pmatrix}1&U_1\\1&U_2\end{pmatrix}^{-1}.
\end{equation}

Conjugating the particle action by $\widehat W_N$ gives the
asserted elliptic matrix. Inversion here uses the shift product.
The constant term of $\widehat K_N$ in $\omega$ is $K_N$,
whose inverse was constructed above using the unit $F_N$.
Factoring out $K_N$ leaves the identity modulo $\omega$, so
the remaining inverse is a formal geometric series.
This comparison applies coefficientwise
also to the rational spectral localizations of
Proposition~\ref{rep:46-faithful}. To see this, take the iterated
skew Laurent field in the consecutive ratios $U_{i+1}/U_i$
and the total-degree variable $U_1$. It contains the indicated
series ring and the rational shift fractions. Nonzero spectral
Laurent polynomials act by invertible diagonal matrices over
this field on the $\mathscr Y$ side. The intertwining relation
therefore extends to their inverses. In particular it applies
to~\eqref{rep:46-realization}.

For a split $\pi$ index the full set of shuffles by $\sigma\tau$
as in Theorem~\ref{rep:cm-particle-cop}, with $\tau$ internal to
the blocks. Write $\widehat K_\pi$ for the block diagonal matrix
with one copy of $\bigotimes_{A\in\pi}\widehat K_{|A|}$ for each
$\sigma$, using the variables of the respective blocks.
On the spectral side first use~\eqref{rep:cm-fact}, then realize
each block on particles and split those particles into singletons.
This gives $\widehat K_\pi\mathscr Y(B)\widehat K_\pi^{-1}$
by the block intertwining identities and transitivity of the
spectral restriction. Mixed rational coefficients are included
by inversion as above. Splitting directly on particles gives
$\widehat K_N\mathscr Y(B)\widehat K_N^{-1}$. The change of
basis from the first to the second is consequently
\begin{equation}\label{rep:cm-T}
 T_{N,\pi}=\widehat K_N\widehat K_\pi^{-1},\qquad
 T_{N,\pi}(\widehat K_\pi\widehat K_\eta^{-1})=T_{N,\eta}
                     \quad(\eta\text{ refining }\pi).
\end{equation}
The middle change of basis is the product of the changes inside
the first blocks, repeated on each shuffle. This proves the
assertion for every parenthesization.
\end{proof}

\paragraph{Support of the ordered intertwiner.}
In fact $K_N$ has support in $-Q_+$. To see this take the
coefficient of $U^\alpha$ in the equation for $w_i$ in
\eqref{rep:cm-K}. In entry $\sigma,\tau$ put $a=\tau^{-1}i$
and write $K_{\sigma\tau}[\alpha]$ for this coefficient.
The equation has left side
\[
 (c_{\sigma^{-1}i}-c_a-h\alpha_a) K_{\sigma\tau}[\alpha].
\]
For $j\ne i$, $b=\tau^{-1}j$, the right side contributes
\[
 g\big([j>i]-[b>a]\big) K_{\sigma,(ij)\tau}[\alpha]
 +g\,\operatorname{sgn}(a-b)
  \sum_{m\ge1}K_{\sigma,(ij)\tau}
      [\alpha+m(e_{\min(a,b)}-e_{\max(a,b)})].
\]
This follows by geometric expansion of~\eqref{rep:cm-split}.
A nonzero term at the same exponent decreases the inversion
number of the column. At a maximal exponent of the support take
a nonzero entry of least column length. Every left multiplier
must vanish, forcing $\sigma=\tau$ and $\alpha=0$ for generic
parameters. Every exponent lies below a maximal one by the
finite union condition. This proves the support assertion.

It also gives convergence of the normal symbol obtained by
replacing $U$ by commuting $Y$ after writing coefficients on the
left. For $N>1$ let $M_s$ bound the absolute values at height
$s=\sum d_i$ for $-\alpha=\sum d_i(e_i-e_{i+1})$, taking the
maximum over entries and a compact set of generic parameters
away from the coefficient poles, with $h$ bounded away from zero.
Choose $a$ with $|\alpha_a|\ge s/N^2$ and use $i=\tau(a)$.
For large $s$ the left multiplier has size at least a positive
constant times $s$. For fixed $j$ at most one summand occurs
at each lower height. Consequently
$sM_s\le C(M_s+\sum_{r<s}M_r)$. Absorbing the first term
bounds the partial sums by a constant times
$\prod_{j=1}^s(1+C'/j)$, of polynomial growth. The number of
exponents at each height also grows at most polynomially.
Thus the symbol converges normally for $|Y_{i+1}/Y_i|<1$.
The statement persists coefficientwise for $\widehat K_N$
since each dressing coefficient is a finite shift sum. It
concerns the normal symbol only. Taking this symbol does not
preserve the shift product, and the estimate gives no bounded
inverse on a space of analytic states.

\subsubsection{A common chamber for all modes}
A negative power of every shift reverses the expansion of
$(U_i-U_j)^{-1}$. Let $r_n$ be the identity for $n>0$ and
the longest permutation for $n<0$. On fully split matrices put
\begin{equation}\label{rep:cm-signed}
 (\widehat\delta_n M)_{\sigma\tau}
       =r_n\delta_n\big(M_{\sigma r_n,\tau r_n}\big),
 \qquad
 \delta_n\big(f(c)U^\alpha\big)=f(c/n)U^{n\alpha}.
\end{equation}
The permutation on the right acts on both the $c_i$ and the $U_i$.
For $n<0$ this sends $U_{i+1}/U_i$ to
$(U_{N+1-i}/U_{N-i})^{|n|}$. No change of expansion is needed
when multiplying modes of opposite signs. We use this operation
on the stated cone of supports, without assuming that reversal
preserves the auxiliary iterated field used for general fractions.

\begin{theorem}\label{rep:cm-cocycle}
The maps~\eqref{rep:cm-signed} act by endomorphisms of the
matrix series algebra, with
$\widehat\delta_n\widehat\delta_m=\widehat\delta_{nm}$.
In the spectral basis the bare ordered modes are
\begin{align}
 J_n&=K_N^{-1}\widehat\delta_n(K_N),&
 J_{nm}&=J_n\widehat\delta_n(J_m),\label{rep:cm-J}\\
 K_N^{-1}\Lambda(A_i[n])K_N
    &=J_n Z_i^n J_n^{-1} &&(n\ne0).
 \label{rep:cm-mode-J}
\end{align}
The rule is compatible with every block refinement. Together
with the identity at $n=0$ it gives the full ordered theta product
coefficientwise in $\omega$.
\end{theorem}
\begin{proof}
Normal multiplication is preserved since shifting $c/n$ by
$n h\alpha$ in the original variables adds $h\alpha$ to the
argument. The signed permutation preserves the support condition,
and $r_n r_m=r_{nm}$. For a finite particle word $P$ the formula
for left multiplication gives
\[
 \Lambda(P)_{\sigma r,\tau r}=r^{-1}\big(\Lambda(P)_{\sigma\tau}\big)
 \quad(r\in S_N).
\]
Consequently $\widehat\delta_n\Lambda(P)=\Lambda(\delta_nP)$
and $\widehat\delta_n Z_i=Z_i^n$. Apply this to
$\Lambda(A_i[1])=K_N Z_i K_N^{-1}$ and use
Theorem~\ref{rep:46-gz-identification}. Inserting
$\widehat\delta_n(K_N K_N^{-1})$ proves the cocycle identity.

For a cut use $K_\pi$ as in~\eqref{rep:cm-T} at $\omega=0$,
write $T_\pi=K_N K_\pi^{-1}$ and put $\pi^n=\pi$ for $n>0$
and $\pi^n=\pi^{\rm rev}$ for $n<0$. Then
\begin{align}
 J_{\pi,n}&=K_\pi^{-1}\widehat\delta_n(K_{\pi^n}),&
 J_{\pi,nm}&=J_{\pi,n}\widehat\delta_n(J_{\pi^n,m}),\nonumber\\
 J_n&=K_\pi^{-1}T_\pi^{-1}\widehat\delta_n(T_{\pi^n})K_\pi J_{\pi,n}.
 \label{rep:cm-compat}
\end{align}
On each shuffle $J_{\pi,n}$ is the tensor product of the
individual block cocycles. This is immediate for positive $n$.
For negative $n$ reversing the full list reverses
the order of the blocks and the order inside each block. More
explicitly, if $r_\pi^{\rm int}$ reverses each block internally
and $b=r_\pi^{\rm int}r_n$, then
\[
 \sigma\tau r_n=(\sigma b)(b^{-1}\tau b)
                               r_{\pi^{\rm rev}}^{\rm int}.
\]
Here $\sigma b$ is a shuffle for the reversed list and $b$
preserves the order inside the corresponding blocks. Thus
$r_n$ on the arguments restores the block order and implements
the separate internal reversals. This accounts
for the permutations in~\eqref{rep:cm-compat}. Substituting two
successive changes of basis into that formula gives the formula
for their product by cancellation. The same matrix identity
holds throughout with $\widehat K$ for the dressed actions.
For the individual Grekov-Zotov factors one first removes
$\widehat W_N$ as in Theorem~\ref{rep:46-gz-identification},
which is why~\eqref{rep:cm-mode-J} uses $K_N$.
At each power of $\omega$ the theta weight leaves finitely many
tuples of indices. Apply~\eqref{rep:cm-mode-J} separately in
each row and multiply from $N$ down to $1$.
\end{proof}

In particular, in the skew semigroup algebra of split matrices
write $\widehat D_n M=\widehat\delta_n(M)\widehat D_n$ and
$\widehat D_n\widehat D_m=\widehat D_{nm}$. The spectral form
of~\eqref{rep:cm-group} on this module is
\[
 P\longmapsto K_N^{-1}\Lambda(P)K_N,\qquad
 D_n\longmapsto K_N^{-1}\widehat D_n K_N=J_n\widehat D_n .
\]
Equations~\eqref{rep:cm-J} and~\eqref{rep:cm-compat} give
the semigroup law and its block compatibility. This realizes
the dilation even though the unextended spherical image fails
the wall test in Section~\ref{rep:cm-blocks}.

The cocycle is already visible at the constant term for two
particles. Let $a=u/(u+g)$ and $b=g/(u+g)$. Expanding
\eqref{rep:cm-K2} in $U_2/U_1$ and using~\eqref{rep:cm-first}
gives
\[
 [1]K_2=f_0\begin{pmatrix}a&b\\0&1\end{pmatrix},\qquad
 [1]J_{-1}=\begin{pmatrix}1+b&-b\\ b&a\end{pmatrix},
\]
where $[1]$ extracts the coefficient of the identity shift.
The second matrix mixes the two lifts. Even in this example
one cannot replace every mode by the corresponding power of
one diagonal translation in the same basis.

\paragraph{Periods and scope.}
The particle coproduct also respects the period operators of
Corollary~\ref{rep:46-two-periods}. On the analytic spaces used
there, in the component $\sigma$ the period matrices are
$G_{\sigma^{-1}\ell}$ and $Q_{\sigma^{-1}p}$. Both operators
factor over the blocks. This follows by moving the permutation
through each translation and exponential. For instance, in entry
$\sigma,\tau$ the conjugation by $G_\ell$ acts by multiplication
on the left by $G_{\sigma^{-1}\ell}$ and on the right by
$G_{\tau^{-1}\ell}^{-1}$. At fixed logarithmic lifts,
\[
 D_n G_\ell(h,g)D_n^{-1}=G_\ell(nh,ng),\qquad
 D_n Q_p(h)D_n^{-1}=Q_p(nh).
\]
The scalar $a_\ell(x)$ is unchanged since $g/h$ is unchanged.
These are identities between the corresponding parameter
presentations. For the finite words they follow directly from
\eqref{rep:46-G}.

Thus the elliptic sheaves admit a coproduct over disjoint block
supports, with a meromorphic continuation of its entries. The
particle algebra has the strictly dilation-equivariant matrix
coproduct~\eqref{rep:cm-particle}. Their comparison is in a
specified chamber after splitting the blocks. In particular the
matrix $K_N$ is not asserted to be a global elliptic kernel.
A coproduct into ordinary unlocalized tensor products of global
regular sections would require a different construction in view
of~\eqref{rep:cm-two-sph}.

%% file: sections/rep-46-walls.tex
\subsection{Adjacent chambers and the dilation cocycle}\label{rep:cm-walls}
How does the intertwiner of Theorem~\ref{rep:cm-bridge} change
when two spectral points exchange their order? The answer
depends on the path around the collision. We calculate the two
continuations in the Gamma normalization of~\eqref{rep:cm-scalar-eq}.
They give the Hecke action of the hypergeometric system
\cite[Theorems~6.7, 6.8 and Corollary~6.9]{LowOpLectures}.
We then lift the calculation to the ordered matrix, including
the elliptic dressing, and to its dilates.

Use $u_i=c_i/h$, $k=g/h$ and a fixed logarithmic lift of $Y$.
Assume generic labels and coupling, so all the denominators and
the distinct exponent conditions used below are satisfied.
An order $\mathfrak c=(i_1,\ldots,i_N)$ specifies the chamber
$|Y_{i_1}|>\cdots>|Y_{i_N}|$. Denote by $\psi_{\mathfrak c}$
the branch $F_N Y^u$ with the order of the positive roots and
of the Gamma factors given by $\mathfrak c$. This notation for
a single branch distinguishes it from the Weyl-invariant kernel
used in the interlacing integral.

\subsubsection{Two particles}
Set $z=Y_2/Y_1$, $d=u_1-u_2$. Divide out the common factor
$(Y_1Y_2)^{(u_1+u_2)/2}$. The branch in the order $(1,2)$ is
\begin{equation}\label{rep:cm-L}
 L_d(z)=\frac{\Gamma(d)}{\Gamma(d+k)}
 z^{-d/2}(1-z)^k\,{}_2F_1(k,k-d;1-d;z).
\end{equation}
Indeed, the equation for the reduced function is
\[
 \left((z\partial_z)^2-\frac{d^2}{4}
                   -k(k-1)\frac{z}{(1-z)^2}\right)L_d=0.
\]
Substituting $z^{-d/2}(1-z)^k$ times a power series gives
Gauss's equation and the coefficient recurrence~\eqref{rep:cm-rec}.

Start on $0<z<1$ with real logarithms. Continue to $z>1$
above $1$ for $\epsilon=+1$ and below it for $\epsilon=-1$,
without winding around zero. Put
\begin{equation}\label{rep:cm-ab}
 a(d)=\frac{\sin\pi(d+k)}{\sin\pi d},\qquad
 b_\epsilon(d)=e^{-\epsilon\pi i d}
                 \frac{\sin\pi k}{\sin\pi d}.
\end{equation}
The two possible continuations are
\begin{equation}\label{rep:cm-L-wall}
 L_d(z)\ \longmapsto\
 a(d)L_{-d}(z^{-1})+b_\epsilon(d)L_d(z^{-1}).
\end{equation}
For clarity, the coefficients of $(-z)^{-k}$ and
$(-z)^{d-k}$ in the connection formula for the hypergeometric
factor are respectively
\[
 \frac{\Gamma(1-d)\Gamma(-d)}
      {\Gamma(k-d)\Gamma(1-d-k)},\qquad
 \frac{\Gamma(1-d)\Gamma(d)}
      {\Gamma(k)\Gamma(1-k)}
\]
by \cite[(15.8.2)]{CMRDLMF}. On this path
$\arg(-z)=\arg(1-z)=-\epsilon\pi$ at the endpoint.
Dividing by the new leading Gamma factors and applying Euler's
reflection formula gives~\eqref{rep:cm-L-wall}.

There are two useful conventions for the matrix. With labels
attached to the original particles, the first branch at the
endpoint is $L_{-d}(z^{-1})$. With labels listed in the new
order, the two columns exchange places. Thus the connection
matrix and the braid matrix are respectively
\begin{equation}\label{rep:cm-braid}
 C_\epsilon(d)=
 \begin{pmatrix}a(d)&b_\epsilon(d)\\
                 b_\epsilon(-d)&a(-d)\end{pmatrix},
 \qquad
 B_\epsilon(d)=C_\epsilon(d)
   \begin{pmatrix}0&1\\1&0\end{pmatrix}.
\end{equation}
The convention is that each row expands a continued source
branch in the target branches. We have
\[
 B_+B_-=1,\qquad
 (B_\epsilon-e^{-\epsilon\pi i k})
 (B_\epsilon+e^{\epsilon\pi i k})=0 .
\]
Indeed $\det B_\epsilon=-1$ and its trace is
$-2\epsilon i\sin\pi k$. Summing the two branches gives the
phase $e^{-\epsilon\pi i k}$ of the gauged regular solution.
At $k=0$ the connection with fixed labels is the identity.

\subsubsection{The ordered matrix in every rank}
Let $K_{\mathfrak c}$ denote~\eqref{rep:cm-K} in the indicated
cone. It is obtained by simultaneous relabeling of the variables
and the shuffle indices. Write
\[
 \mathcal K_{\mathfrak c}(c,Y)=K_{\mathfrak c}Y^u,\qquad
 \mathcal K_{\mathfrak c,\omega}(c,Y)
       =\Lambda(\widehat W_N)\mathcal K_{\mathfrak c}(c,Y),\qquad
 \psi_{\mathfrak c,\omega}=W_N\psi_{\mathfrak c}.
\]
The notation $K_{\mathfrak c}Y^u$ means that each entry acts
on the free exponential. We continue these functions, avoiding
products of series from incompatible cones.

Let $i,j$ be consecutive in $\mathfrak c$, in that order, let
$s=(ij)$, and let $\mathfrak c'$ exchange them. Set $d=u_i-u_j$,
$z=Y_j/Y_i$. Denote the right permutation on the row labels by
$(P_s^{\rm R}v)_\sigma=v_{\sigma s}$. For a function of $c$
with values in matrices define
\begin{equation}\label{rep:cm-wall-op}
 (\mathcal R^\epsilon_{ij} f)(c)=
     a(d)f(c)+b_\epsilon(d)P_s^{\rm R} f(sc).
\end{equation}
On scalar branches omit $P_s^{\rm R}$.

\begin{theorem}\label{rep:cm-wall-thm}
For a simple crossing with the two detours of~\eqref{rep:cm-L-wall},
\begin{align}
 \psi_{\mathfrak c,\omega}&\longmapsto
       \mathcal R^\epsilon_{ij}\psi_{\mathfrak c',\omega},
       \nonumber\\
 \mathcal K_{\mathfrak c,\omega}&\longmapsto
       \mathcal R^\epsilon_{ij}\mathcal K_{\mathfrak c',\omega}.
 \label{rep:cm-wall-rule}
\end{align}
These identities hold coefficientwise in $\omega$. The transition
on the $N!$ assignments of the labels in successive slots is the
direct sum of the two-color matrices $B_\epsilon(u_i-u_j)$,
using the labels occupying the two slots in each pair.
The resulting adjacent generators satisfy the braid relations.
\end{theorem}
\begin{proof}
First take $\omega=0$. The $N!$ scalar branches with permuted
exponents form a basis of the joint hypergeometric system in
each chamber \cite[Theorem~6.7]{LowOpLectures}. The gauge
$J_0$ is taken locally. To compute the connection constants
use the successive ratios $q_l=Y_{i_{l+1}}/Y_{i_l}$ and keep
all but $q_r=z$ small, where $i_r=i$. The local monodromies
around the other $q_l=0$ commute with continuation in $z$
along the chosen path. Their exponents modulo integers are
the tail sums $\sum_{t>l}u_{i_t}$. In the new chart $z$
is inverted and the neighboring ratios are multiplied by $z$.
The exponents for $l\ne r$ therefore leave precisely the two
assignments differing by $s$.

We justify extracting the leading coefficients in the other
ratios during continuation. For a row $\sigma$ of
$\mathcal K_{\mathfrak c}$ write $v_\tau$ for its entries.
The equation for $w_{\tau(a)}$ in~\eqref{rep:cm-split} gives
\begin{equation}\label{rep:cm-wall-ode}
 hE_a v_\tau=c_{\sigma^{-1}\tau(a)}v_\tau
 -g\sum_{b\ne a}\left([\tau(b)>\tau(a)]
          -\frac{Y_a}{Y_a-Y_b}\right)v_{\tau(ab)} .
\end{equation}
Here right multiplication by a rational function of $U$ on
the kernel becomes ordinary multiplication by the same function
of $Y$. Right multiplication by $c_a$ gives $hE_a$.
With $Y_{i_1}$ fixed, $z\partial_z=\sum_{t>r}E_{i_t}$.
After removing the initial powers of the other ratios the
coefficients of this ordinary differential system are holomorphic
in those ratios down to zero along any fixed compact detour
avoiding $0,1$. Analytic dependence on parameters permits
setting them to zero. Each row sum is $\psi_{\mathfrak c}$.
In its recurrence only the multiples of $e_i-e_j$ remain.
All Gamma factors involving the other letters are common to
the two possible assignments. This is exactly~\eqref{rep:cm-L},
with the common powers restored. Thus~\eqref{rep:cm-L-wall}
gives the first identity at zero.

For the ordered lift take a generic linear combination
$L=\sum_a t_a\mathsf U_a$. Form the matrix
$V_{\tau m}=(\sum_a t_a Y_{\tau^{-1}a})^m$, $0\le m<N!$.
The column construction in Theorem~\ref{rep:cm-bridge} gives
\[
 (\mathcal K_{\mathfrak c} V)_{\bullet m}
       =\mathscr C(L^m)(\mathbf v\psi_{\mathfrak c}).
\]
Both coefficients in~\eqref{rep:cm-ab} have period one in $d$.
They commute with every integral shift of $c/h$. Also
$f(c)\mapsto P_s^{\rm R} f(sc)$ commutes with $\Lambda(P)$
for every finite particle word by shuffle covariance.
Consequently the scalar continuation gives the second identity
after inverting $V$ at generic points. Analytic continuation
removes the auxiliary choice of the $t_a$.

The same argument applies to every coefficient of the dressing
$\Lambda(\widehat W_N)$. In fact~\eqref{rep:46-ordered} gives
the useful stronger equality
\begin{equation}\label{rep:cm-wall-dress}
 \mathcal K_{\mathfrak c,\omega}=
 \mathcal K_{\mathfrak c}+
 \frac{\mathbf v\mathbf v^{\mathsf T}}{N!}
           (\psi_{\mathfrak c,\omega}-\psi_{\mathfrak c}).
\end{equation}
Indeed $\mathscr C(e)\mathcal K_{\mathfrak c}=
\mathcal K_{\mathfrak c}\mathbf v\mathbf v^{\mathsf T}/N!$
and $W_N$ is permutation invariant. Finally exchanges of
disjoint slots commute. For three consecutive slots the two
positive braid paths are homotopic in the configuration space.
Uniqueness of continuation in the basis at $\omega=0$ proves
the braid identity, and the matrices are unchanged at every
elliptic order. This is the explicit normalization of the
monodromy in \cite[Theorem~6.8]{LowOpLectures}.
\end{proof}

\subsubsection{Pullback by a specified mode}
For $n\ne0$ write $\mathfrak c^n=\mathfrak c$ for $n>0$
and reverse the order for $n<0$. To keep the particle names
fixed we move the reversal from~\eqref{rep:cm-signed} to
the source chamber. In this convention
\begin{equation}\label{rep:cm-wall-J}
 J_{\mathfrak c,n}=K_{\mathfrak c}^{-1}\delta_n K_{\mathfrak c^n},
 \qquad
 J_{\mathfrak c,nm}=J_{\mathfrak c,n}
                     \delta_n J_{\mathfrak c^n,m}.
\end{equation}
Simultaneous reversal of the variables and both shuffle indices
recovers~\eqref{rep:cm-J} in the initial order. Here $\delta_n$
takes one cone into the other and acts entrywise.

\begin{corollary}\label{rep:cm-wall-dilation}
Along a lift of the simple detour under $Y\mapsto Y^n$ on
the logarithmic cover, the transition for $K_{\mathfrak c}
J_{\mathfrak c,n}$ is~\eqref{rep:cm-wall-op} with $d$ replaced
by $d/|n|$. It composes with the rule~\eqref{rep:cm-wall-J}.
The same assertion holds with every $K$ dressed and the cocycle
formed from the dressed matrices.
\end{corollary}
\begin{proof}
For $(T_n f)(c,Y)=f(c/n,Y^n)$ the defining identity is
\[
 (K_{\mathfrak c}J_{\mathfrak c,n})Y^u
          =T_n\mathcal K_{\mathfrak c^n}(c,Y).
\]
The ratio in the pulled-back order is $z^{|n|}$. Reversing
the pair for negative $n$ also changes the sign of the label
difference. Hence $T_n$ carries the source wall operator to
the indicated one, with the same detour sign. Since
$T_nT_m=T_{nm}$ the two successive continuations give exactly
the coefficients at $d/|nm|$. This argument continues the
kernel of the product. It uses no pointwise inversion of a
normal symbol.
\end{proof}

The lifted path must avoid the other preimages of $z^{|n|}=1$.
The coefficients at $d/|n|$ have the required period for shifts
by $nh$, and generically fail to have period for shifts by $h$
when $|n|>1$. In particular one cannot commute all modes
through a single unchanged numerical braid matrix.

%% file: sections/rep-46-alcoves.tex
\subsection{The affine wall and the elliptic spectral matrix}
\label{rep:cm-affine}
The finite walls did not see $\omega$. To find where the second
period enters, consider the remaining wall $Y_N=\omega Y_1$.
Already for two particles the orders on the logarithmic cover
involve two ratios
\[
 q_1=Y_2/Y_1,\qquad q_0=\omega Y_1/Y_2.
\]
Their interchange sends $(Y_1,Y_2)$ to $(Y_2,\omega Y_1)$.
We will see that it sends $d$ to $-d-(k-1)$. In particular
the affine exchange and the exchange at $Y_1=Y_2$ act on
different pairs of labels.

\subsubsection{The affine expansion of the single branch}
Take the initial order $(1,\ldots,N)$ and omit its subscript.
Write $b=k-1$, $q_i=Y_{i+1}/Y_i$ for $1\le i<N$,
$q_0=\omega Y_1/Y_N$, and
\[
 \alpha_i=e_i-e_{i+1}\quad(1\le i<N),\qquad
 \alpha_0=e_N-e_1,\qquad
 \gamma(l)=\sum_{i=0}^{N-1}l_i\alpha_i .
\]
Then $q^l=\omega^{l_0}Y^{-\gamma(l)}$. Use the positive real
affine roots in simple-root coordinates. Explicitly a vector
$\beta$ in the sum below counts visits along a nonempty
consecutive string of vertices of the cyclic list $0,\ldots,N-1$,
of length not divisible by $N$. Full turns before the last
partial turn are allowed.

\begin{proposition}\label{rep:cm-affine-rec}
For $N\ge2$ the normalized branch has the expansion
\begin{align}
 \chi_u(q)&=\frac{\psi_{\omega}(c,Y)}{f_0(c)Y^u}
       =\sum_{l\in\mathbb Z_{\ge0}^N} A_l(u)q^l,\qquad A_0=1,
          \nonumber\\
 \left(-u\cdot\gamma(l)+\tfrac12\|\gamma(l)\|^2+b l_0\right)A_l
   &= k(k-1)\sum_\beta\sum_{m\ge1}m A_{l-m\beta}
                 \qquad(l\ne0).
 \label{rep:cm-affine-rec-eq}
\end{align}
Take coefficients outside the orthant to be zero. The identity
is formal at generic parameters. For fixed generic $u,k$ the
series converges normally on $|q_i|<1$ for all $i$.
The two continuations across a simple finite wall use the
separate upper and lower detours of~\eqref{rep:cm-L-wall}.
\end{proposition}
\begin{proof}
The operator equation following~\eqref{rep:46-heat} applies
to a single branch. Indeed each Laurent coefficient of
$V_\omega$ passes through $\psi$ by~\eqref{rep:cm-scalar-eq}.
Thus
\[
 \mathsf H(\omega)\psi_\omega=
 \left(-\tfrac12\sum_i c_i^2+(k-1)h^2\omega\partial_\omega\right)
                  \psi_\omega
\]
with derivative at fixed $Y$. After removing $f_0 Y^u$,
the kinetic term at $q^l$ uses the exponent $u-\gamma(l)$.
Each ordered pair potential divided by $h^2$ contributes the
two directions around the cycle. For $i<j$ these are the
positive powers of $\omega^rY_j/Y_i$ and of
$\omega^{r+1}Y_i/Y_j$, $r\ge0$, weighted by the power and
by $k(k-1)$. They give precisely the strings in
\eqref{rep:cm-affine-rec-eq}.

At each fixed $l_0$ the finite shift property of the dressing
bounds the other indices below. At $l_0=0$ the expansion is
\eqref{rep:cm-rec}. Induct on $l_0$ and then on the sum of the
remaining indices. The terms with $\beta_0>0$ come from earlier
orders and those with $\beta_0=0$ strictly lower the latter sum.
Hence any coefficient with a negative index vanishes, since
the diagonal factor is nonzero generically. This proves both
the support and the recurrence.

First take $b\notin(-\infty,0]$. On a compact set of
nonresonant parameters in this range the absolute value
of the diagonal factor for $l\ne0$ is bounded below by
$C|l|$, where $|l|=\sum_i l_i$. Indeed rotation by
$e^{-i\arg(b)/2}$ bounds the real part of the two highest
terms below by a positive multiple of $\|\gamma(l)\|^2+l_0$.
Absorb the linear term and use
$l_i=l_0+\sum_{a=1}^i\gamma(l)_a$. Only finitely many
nonresonance conditions remain on such a compact set.
The sum of absolute values at height $s$ is therefore majorized
by the coefficient of $t^s$ in
\[
 \exp\left(C'\int_0^t
   \left(N\sum_{\substack{j>0\\N\nmid j}}\sum_{m>0}m v^{mj}\right)
                       \frac{dv}{v}\right).
\]
This follows by logarithmic differentiation and comparison
with the recurrence. The majorant is analytic for $|t|<1$.

We extend the bound to generic fixed $k$ on the omitted ray.
Fix $u$ away from resonances of the trigonometric recurrence
at every integral translate, with $u_i-u_j\notin\mathbb Z$.
At $|l|=s$ the expression
\[
 P_s(k) A_l(u),\qquad
 P_s(k)=\prod_{i<j}\prod_{a=0}^{2s-1}
                \left(1+\frac{k}{u_i-u_j+a}\right)
\]
is a polynomial in $k$. Indeed, return to~\eqref{rep:46-W}.
Each coefficient of the dressing is polynomial in $k$ at
fixed $h,u$ because the minuscule shift denominators are
independent of $k$. Every shift $U^\eta$ at order $l_0$ has
$\sum_i|\eta_i|\le2l_0$. In~\eqref{rep:46-tilt} a pair of
power sums of indices $m,-m$ costs at least $m$ in elliptic
order and at most $2m$ in shift length by Newton's identities
and~\eqref{low:rrsrest}. For negative powers use elementary
functions of the inverse translations, which shift subsets
backward. The trigonometric recurrence after removing its
leading coefficient is polynomial in $k$. The only remaining
denominators involving $k$ come from $f_0(c+h\eta)/f_0(c)$.
A positive increment $\eta_i-\eta_j$ gives the corresponding
initial segment of the displayed product, and a negative
increment gives no such denominator. This proves polynomiality.
At infinity~\eqref{rep:cm-affine-rec-eq} bounds the growth
degree of $A_l$ by $2s$ by induction. Thus the polynomial has
degree at most $C_N s$.

On bounded $k$ sets the product $P_s$ grows at most polynomially
in $s$, as does its inverse away from its zeros, by the harmonic
sum bound. Choose a closed segment of positive length off the
omitted ray and free of resonances. The first part of the proof
gives a uniform subexponential bound there. Lagrange interpolation
in equally spaced nodes on this segment gives a bound $C^s$
for $|P_s A_l|$ on any fixed disc. Indeed for degree $m$ the
sum of the absolute interpolation weights is bounded by
$(C_1 m)^m 2^m/m!$ there. For any sequence $|l|=s$ apply the
submean inequality to $s^{-1}\log|P_s A_l|$ on a circle about
the desired $k$. Its upper limit is at most zero almost everywhere
on the circle by the first part, and the interpolation bound
gives a uniform upper bound. The reverse Fatou inequality gives
the same upper limit at the center. Taking the largest coefficient
at each height, dividing by $P_s$ off its zeros, and using the
polynomial number of indices at height $s$ proves the assertion.
Here genericity excludes the indicated Gamma divisors and the
zero pivots of~\eqref{rep:cm-affine-rec-eq}.
\end{proof}

\paragraph{Analytic continuation at a regular wall.}
The preceding convergence also gives the analytic interpretation
of~\eqref{rep:cm-wall-rule} for these parameters.
We give the details since an expansion at fixed $\omega$ need
not converge after making a change of lift term by term.
Near $|q_i|=1$, $q_i\ne1$, with the other moduli strictly
below one, use $z=q_i$ as transverse coordinate. The potential
is analytic there. Sum the pure $i$ string to $z/(1-z)^2$
and use the convergent expansions for the other strings.
In the equation for $\chi$ the coefficient of
$(z\partial_z)^2$ is $\|\alpha_i\|^2/2=1$.

For a direct continuation argument expand in the other ratios
with multi-index $\nu$. The two unknowns at index $\nu$ are the
coefficient and its $z$ derivative divided by $1+|\nu|$.
On a small disc around the given wall point their first-order
system has diagonal matrix blocks bounded by $C(1+|\nu|)$.
This follows from~\eqref{rep:cm-affine-rec-eq} by replacing
$l_i$ by $z\partial_z$. The remaining terms are convolutions
with analytic potential coefficients. Choose tangential radii
strictly between the desired moduli and one, shrinking the disc
so that the potential converges absolutely at these radii.
Along a path of length $s$ starting inside the chamber shrink
each chosen radius by $e^{-Cs}$ with $C$ sufficiently large.
In the sum of the norms weighted by these radii the derivative
of the weights absorbs the term $C|\nu|$. The convolution is
bounded by the absolute potential sum times the weighted norm.
Gronwall's inequality first on finite truncations and then on
their limit gives continuation for a length independent of
the distance of the starting slice to the wall. The initial
norm is finite by normal convergence. Taking a sufficiently
short crossing and shrinking the target radii slightly once
more gives the required normally convergent analytic germs.

For a finite wall both chambers therefore continue to a common
neighborhood. For small $|\omega|$ their Taylor coefficients
agree under~\eqref{rep:cm-wall-rule}, and the identity extends
along the wall with the indicated detour by analytic continuation.
One may vary the other ratios inside the polydisc, keeping the
wall angle in either open half-circle. Formula~\eqref{rep:cm-wall-dress}
gives the same conclusion for the ordered matrix. The argument
does not cross the collision itself.

\subsubsection{Cyclic change of lift}
On logarithmic lifts put
\[
 \Omega Y=(Y_2,\ldots,Y_N,\omega Y_1),\qquad
 \rho u=(u_2,\ldots,u_N,u_1+b),\qquad
 r(u)=\prod_{j>1}a(u_1-u_j)^{-1}.
\]
Write $\psi_\omega(hu,Y)$ to display the particle argument.
\begin{theorem}\label{rep:cm-rotation}
The normalized series is invariant under simultaneous rotation
of ratios and labels. In the Gamma normalization,
\begin{align}
 \chi_{\rho u}(q_1,\ldots,q_{N-1},q_0)&=\chi_u(q_0,q_1,\ldots,q_{N-1}),
              \nonumber\\
 \psi_\omega(h\rho u,\Omega Y)
   &=\omega^{u_1+b}Y_1^b\,r(u)\,\psi_\omega(hu,Y).
 \label{rep:cm-cyclic}
\end{align}
After a scalar normalization on the logarithmic cover, the
finite braid matrices and this change of lift give an affine
braid action on the extended orbit of the labels.
\end{theorem}
\begin{proof}
Let $l'_i=l_{i+1}$ cyclically. Then $\gamma(l')$ rotates
$\gamma(l)$ in the same direction. Since $\gamma(l)_1=l_1-l_0$,
\[
 -\rho u\cdot\gamma(l')+b l'_0=-u\cdot\gamma(l)+b l_0 .
\]
Rotation preserves the strings in the recurrence, which proves
the first identity. For $x=u_1-u_j$ the changed Gamma factor
divided by the original one equals
\[
 \frac{\Gamma(-x-b)\Gamma(x+k)}
      {\Gamma(1-x)\Gamma(x)}
      =\frac{\sin\pi x}{\sin\pi(x+k)}.
\]
The remaining factor is $(\Omega Y)^{\rho u}/Y^u$.
For $b\ne0$ multiply the wave by $\omega^{-\sum u_i^2/(2b)}$.
The factor involving $Y,\omega$ in the second identity then
reduces to $(\omega^{1/2}Y_1)^b$, common to the labels.
Multiplication in addition by
$\exp(-b\sum_i(\log Y_i)^2/(2\log\omega))$ cancels it.
Both changes preserve the finite braid matrices by symmetry.

In slot order fix one sign and let $B_i$ act on functions
of $u$ by
\[
 (B_i f)(u)=b_\epsilon(u_i-u_{i+1})f(u)
                +a(u_i-u_{i+1})f(s_i u),\qquad
 (\mathcal L f)(u)=r(\rho^{-1}u)f(\rho^{-1}u).
\]
The latter is exactly the label part of~\eqref{rep:cm-cyclic}.
The symmetry of $r$ in the last $N-1$ variables gives
$\mathcal L^{-1}B_i\mathcal L=B_{i+1}$ for $1\le i<N-1$.
Since $a(x)a(-x-b)=1$, the multipliers cancel in $N$
iterations and $\mathcal L^N f(u)=f(u-b(1,\ldots,1))$.
This commutes with every $B_i$. Thus the remaining generator
is
\begin{align}
 B_0&=\mathcal L^{-1}B_{N-1}\mathcal L,\qquad
 d_0=u_N-u_1-b,\nonumber\\
 (B_0 f)(u)&=b_\epsilon(d_0)f(u)
    +a(d_0)\frac{r(s_0u)}{r(u)} f(s_0u),\label{rep:cm-B0}\\
 s_0u&=(u_N-b,u_2,\ldots,u_{N-1},u_1+b).\nonumber
\end{align}
It is the exchange of the last two entries of $\Omega Y$.
Cyclic conjugation proves all adjacent braid and distant
commutation relations for $N\ge3$. For $N=2$ the two affine
simple reflections have no finite braid relation. In that case
$s_0$ sends $d$ to $-d-2b$ and the finite reflection sends it
to $-d$. Already these generate the translations by $2b$.
\end{proof}

For the first period $x_i=\log Y_i\mapsto x_i+2\pi i$
inside the alcove, the normalized series is single-valued and
the original branch acquires $e^{2\pi i u_i}$. For the second
period~\eqref{rep:cm-cyclic} compares the two ordered lifts.
A path that crosses intervening walls must include the corresponding
braid factors. The translation of a label in particle units is $hb=g-h$,
the same one that occurs in~\eqref{rep:46-G}. More precisely,
take $\log(-s)=\tfrac12\log\omega+\pi i$ in
Corollary~\ref{rep:46-two-periods}. At $c'=c+hb e_1$,
$a_{e_1}^{-1}G_{-e_1}$ sends the original branch to
$e^{\pi i b}\omega^{u_1+b}Y_1^b\psi_\omega(c,Y)$.
After cyclic relabeling the ratio of the continued branch
in~\eqref{rep:cm-cyclic} to this change of lift is therefore
$e^{-\pi i b}r(u)$, periodic under every integral shift of $u$.
In particular,
at generic coupling the finite set of $N!$ assignments alone
cannot carry all the affine exchanges. The formulas are formal
after extracting the leading powers, and analytic on the open
alcoves for the parameters of Proposition~\ref{rep:cm-affine-rec}.
They describe the individual branches of the heat equation.

\subsubsection{The ordered change of lift}
We give the extra matrix required on the ordered module.
Use ordinary products of matrices of functions in this paragraph.
Let $E_Y=\mathbf v\mathbf v^{\mathsf T}/N!$ and set
\[
 L_u(Y)=\frac{\mathcal K(c,Y)}{f_0(c)Y^u},\qquad
 Q_u(Y)=L_u(Y)(1-E_Y)+E_Y .
\]
Then $Q_u\mathbf v=\mathbf v$. The constant matrix of $L_u$
is invertible. For example, the support proof after
Theorem~\ref{rep:cm-bridge} makes it triangular in inversion
length. In a row $\sigma$ all entries of shorter length and
all others of equal length vanish successively by the equation
for $w_i$. If its diagonal entry vanished the entire row would
vanish by the same induction, contradicting the row sum one.
Since $L_u\mathbf v$ is a scalar multiple of $\mathbf v$
with leading coefficient one, $Q_u(0)$ is invertible. Formally
one first inverts this constant matrix. Analytically, on a small
polydisc in the finite ratios we have
$\|Q_u(0)^{-1}Q_u(Y)-I\|<1$ in a submultiplicative matrix norm,
so the inverse series converges normally on compact subsets.
The adjugate formula extends that inverse meromorphically in the
chamber. This is ordinary matrix inversion of the symbol.

\begin{proposition}\label{rep:cm-ordered-rot}
On the normalized matrices $M_u(Y)=\mathcal K_\omega(c,Y)/(f_0(c)Y^u)$
the cyclic transition in fixed slot indices is
\begin{equation}\label{rep:cm-ordered-cycle}
 M_{\rho u}(\Omega Y)=
     Q_{\rho u}(\Omega Y)Q_u(Y)^{-1} M_u(Y).
\end{equation}
It fixes $\mathbf v$ and the product of $N$ successive
transition matrices is the identity. For generic parameters
the transition depends on the positions in every rank $N\ge2$.
\end{proposition}
\begin{proof}
By~\eqref{rep:cm-wall-dress},
\[
 M_u(Y)=Q_u(Y)\big(1-E_Y+\chi_u(q)E_Y\big).
\]
Apply~\eqref{rep:cm-cyclic}. The product telescopes since
$Q_u$ depends only on the differences of the $u_i$ and ratios
of the $Y_i$. This dependence follows directly from the
recurrence for $K_N$ and the normalization by $f_0$.

To see the dependence explicitly, restrict $L_u$ to the
one-variable face $z=q_1$, $q_2=\cdots=q_{N-1}=0$.
Use $d=u_1-u_2$, $s=(12)$, and put
\[
 T_d^k(z)=(1-z)^k\,{}_2F_1(k,k-d;1-d;z).
\]
With $L_0=L_u(0)$ in the finite ratios, one has
\begin{equation}\label{rep:cm-face}
 L_u\big|_{\rm face}=L_0
 \left(T_d^k(z)\frac{1+P_s^{\rm R}}2+
       T_d^{k+1}(z)\frac{1-P_s^{\rm R}}2\right).
\end{equation}
Indeed the identity column of $L_0$ is a multiple of the
identity basis vector by triangularity. Its column $s$ is
obtained by applying $\mathscr C(S_1)$, so its entries in
rows $1,s$ are that multiple times $k/d,1+k/d$, respectively.
For the coefficient $L_m$ at $z^m$, $m>0$,
\eqref{rep:cm-wall-ode} gives
\[
 (u_{\sigma^{-1}1}-u_1+m)(L_m)_{\sigma,1}
                  =-k\sum_{j<m}(L_j)_{\sigma,s}.
\]
The identity column stays supported on $1,s$. All columns are
obtained from it by the finite group generators, since
$\mathscr C(S_i)L_u=L_u P_{i,i+1}$. Hence on the face
$L_u=L_0(A+B P_s^{\rm R})$ with $A(0)=1,B(0)=0$.
Using the two rows in the last recurrence and $D=z\partial_z$
gives
\[
 DA=-\frac{k B}{1-z},\qquad (D-d)B=-\frac{kz A}{1-z}.
\]
It follows that
$D(D-d)(A\pm B)=k(k\mp1)z(A\pm B)/(1-z)^2$.
The normalized solutions are $T_d^k$ and $T_d^{k+1}$,
respectively. This proves~\eqref{rep:cm-face}.

In particular, for $N=2$ put $d'=-d-b$ and
$D_d(z)=d\,T_d^{k+1}(z)/(d+k)$. In the basis
$(1,1)^{\mathsf T},(1,-1)^{\mathsf T}$, equations
\eqref{rep:cm-K2} and~\eqref{rep:cm-face} give
\[
 Q_u=\begin{pmatrix}1&-k D_d(q_1)/d\\0&D_d(q_1)\end{pmatrix},
 \qquad
 Q_{\rho u}Q_u^{-1}=
 \begin{pmatrix}
 1& k/d-(k/d') D_{d'}(q_0)/D_d(q_1)\\
 0& D_{d'}(q_0)/D_d(q_1)
 \end{pmatrix}.
\]
Thus the alternating component sees the multiplicity $k+1$.
In every rank $P_s^{\rm R}$ has both eigenspaces of dimension
$N!/2$. Replacing the action on $\mathbf v$ by one removes
one factor $T_d^k$ from the determinant. Hence
\[
 [q_1]\log\det Q_u=
 \frac{(N!/2-1)k(k-1)+(N!/2)k(k+1)}{1-d}
 =\frac{k((N!-1)k+1)}{1-d}.
\]
The rotated determinant has no pure
$q_1$ term for independent $q_0,\ldots,q_{N-1}$.
The displayed nonzero coefficient cannot come from a function
of $\omega=\prod_i q_i$ alone. This also excludes position
independent left and right changes of basis in these normalized
frames.
\end{proof}

This ordered change of lift is a matrix on the normal kernels
in the indicated charts. Its entries can themselves have
monodromy. Formula~\eqref{rep:cm-ordered-cycle} does not
assert an equality of fractions of shift operators.

\paragraph{Affine walls under dilation.}
At fixed $Y$ simultaneous scaling of $c,h,g$ leaves $u,k$
unchanged. For the mode operation at fixed $h,g,\omega$ use
the pullback of Corollary~\ref{rep:cm-wall-dilation}.
On logarithmic variables put $x=\log Y$, and let $r_n$ be
as in~\eqref{rep:cm-signed}. With the order restored the map of
arguments is
\[
 t_n(x,u)=(n r_n x,r_n u/n).
\]
Conjugate the cyclic map $(x,u)\mapsto(\log\Omega Y,\rho u)$
by $t_n$, taking $t_n^{-1}$ on the left. For $n>0$ the last
increment in $x$ becomes $(\log\omega)/n$ and the last increment
in $u$ becomes $nb$. For $n<0$ the order is reversed as well.
The pullback of~\eqref{rep:cm-ordered-cycle} uses these arguments
and the corresponding permutation of shuffle indices. Thus
the affine transitions compose under repeated pullbacks since
$t_n t_m=t_{nm}$. In particular the affine wall for $n>0$
is now $Y_N^n=\omega Y_1^n$. The additional preimages matter
for comparing different modes on the same elliptic curve.

\subsubsection{Comparison with Felder's elliptic matrix}
\label{rep:cm-felder}
There is an elliptic spectral family containing the calculated
braids as limits. Its extra spectral difference $v$ is independent
of the label difference $d$ and of the chamber ratio $Y_j/Y_i$.
Use the odd theta function $\vartheta$ with periods $1,\tau$
and $\omega=e^{2\pi i\tau}$. With the same row convention
as~\eqref{rep:cm-braid} set
\begin{equation}\label{rep:cm-FV}
 \check R(v,d)=
 \frac{1}{\vartheta(v+k)\vartheta(d)}
 \begin{pmatrix}
 \vartheta(k)\vartheta(d+v)&\vartheta(v)\vartheta(d+k)\\
 \vartheta(v)\vartheta(d-k)&\vartheta(k)\vartheta(d-v)
 \end{pmatrix}.
\end{equation}
This is the distinct-color sector of the same elliptic quantum
group that enters oval~3. The parameter used for the interaction
in this comparison is $k$.

\begin{proposition}\label{rep:cm-felder-thm}
Place~\eqref{rep:cm-FV} on every pair of assignments differing
by exchange of slots $i,i+1$, taking $d$ in the first assignment.
On the sector with every color used once,
\begin{align}
 \check R_i(v)\check R_i(-v)&=1,\nonumber\\
 \check R_i(v)\check R_{i+1}(v+w)\check R_i(w)
  &=\check R_{i+1}(w)\check R_i(v+w)\check R_{i+1}(v).
 \label{rep:cm-FV-yb}
\end{align}
These identities are preserved under a common signed mode
pullback. The finite braids are recovered by
\begin{equation}\label{rep:cm-FV-deg}
 \lim_{\operatorname{Im}v\to\epsilon\infty}
 \lim_{\omega\to0}\check R(v,d)=e^{\epsilon\pi i k} B_\epsilon(d).
\end{equation}
For generic $k$ the spectral exchange with transported spectral
differences cannot be identified with the continuation around
the collision by a single-valued change of chamber bases.
\end{proposition}
\begin{proof}
In the conventions of Felder and Varchenko
\cite[\S2]{CMRFVR}, set $\gamma=k$, take the dynamical
coordinates to be $u$, and let $P$ exchange the tensor factors.
Substitution of their two entries gives precisely
$(P R_{\rm FV}(-v,u))^{\mathsf T}$ on the ordered pair of colors.
The third color in the dynamical Yang-Baxter equation shifts
only a coordinate absent from the active difference. This
remains true after every exchange because the three colors
are distinct. Thus their equation and unitarity give
\eqref{rep:cm-FV-yb} after the transposition and slot exchange.
This argument does not remove the dynamical shifts in sectors
with repeated colors.

All entries have period one in $d$. Replacing the entire list
of labels by $u/|n|$ in the restored order gives the same
identities and the period required by the shifts $nh$.
Equivalently one may first apply the argument pullback $t_n$
and use its order of slots. The affine generator can likewise
be defined by $\mathcal L^{-1}\check R_{N-1}(v)\mathcal L$,
with $\mathcal L$ pulled back along with the labels. The
conjugation argument of Theorem~\ref{rep:cm-rotation} gives
the affine spectral braid relations for $N\ge3$.

The requirement of a common scale has a simple test.
Write $B_i^{[r]}$ for the positive braid with $d$ divided by
a positive integer $r$. In the proposed identity
\[
 B_1^{[r]}B_2^{[s]}B_1^{[t]}=B_2^{[t]}B_1^{[s]}B_2^{[r]}
\]
compare the entry from $123$ to $231$. After canceling the
common factor $b_+((u_2-u_3)/t)$ one needs
\[
 a(x/r)a(y/s)=a(x/s)a(y/r),\qquad
 x=u_1-u_2,\quad y=u_1-u_3 .
\]
This forces $r=s$ by the pole lattices for generic $k$.
The entry to $312$ likewise forces $s=t$. Thus assigning
independent scales to the three crossings already fails in
the trigonometric limit.

In the first limit in~\eqref{rep:cm-FV-deg} the theta ratios
become sine ratios. In the second,
$\sin\pi(v+x)/\sin\pi v\to e^{-\epsilon\pi i x}$, giving the
displayed entries. Finally two positive half turns based at
the same unordered pair have monodromy $B_+^2$ with eigenvalues
$e^{-2\pi i k}$ and $e^{2\pi i k}$. Exchanging the ordered auxiliary parameters twice gives
$\check R(v)\check R(-v)=1$. A single-valued change of basis
and a scalar factor preserve the eigenvalue ratio, proving
the obstruction.
\end{proof}

We next give a geometric meaning to $v$ and determine which
of the coproducts admit this exchange.

%% file: sections/rep-46-universal.tex
\subsection{The opposite coproduct and the Poincar\'e line}
\label{rep:cm-universal}
Can the matrix of Proposition~\ref{rep:cm-felder-thm} exchange
the two factors of our coproduct? There are two different answers.
On ordered particles we construct an elliptic intertwiner for
arbitrary blocks with marked points. It acts by permuting the
arguments as well as the shuffle indices. On the stable spherical
algebra the two formal expansions differ by a distribution at a
collision. We show that no invertible element of either completed
tensor product of Section~\ref{rep:cm-stable} implements this
exchange at generic coupling. On Bloch waves with rational
coefficients we give an explicit intertwiner between the two
expansions (Proposition~\ref{rep:cm-Bloch-R}).

\subsubsection{Two particles and two marked points}
Use additive coordinates on $E_\omega$ and identify the dual curve
by the origin. Write $[x]=\vartheta(x\mid\tau)$ in this subsection.
Use the normalized Poincar\'e line $\mathcal P$ with
$\mathcal P(\,\cdot\,,y)=\mathcal O([-y]-[0])$, where the
brackets in the divisor denote points. The same Kronecker function
as in the Lax matrix gives its meromorphic section, using the
invariant differential for the residue \cite[\S3]{RepCMSprang},
\[
 \Phi(x,y)=\frac{\vartheta'(0)[x+y]}{[x][y]},\qquad
 \Phi(x+\tau,y)=e^{-2\pi i y}\Phi(x,y),\qquad
 \Phi(x,y+\tau)=e^{-2\pi i x}\Phi(x,y).
\]
Mark two evaluation points $z_1,z_2$ and put $v=z_1-z_2$.
Indeed the ratio of the two restrictions
$\mathcal P(\,\cdot\,,z_1)\otimes\mathcal P(\,\cdot\,,z_2)^{-1}$
is $\mathcal P(\,\cdot\,,v)$. This gives a relative Picard
coordinate. The construction requires these marks as extra data.

Put $u_i=c_i/h$, $d=u_1-u_2$ and $k=g/h$. The identity
\begin{equation}\label{rep:cm-Kronecker-R}
 \check R(v,d)=\frac{1}{\Phi(v,k)}
 \begin{pmatrix}
 \Phi(d,v)&\Phi(d,k)\\
 \Phi(-d,k)&\Phi(-d,v)
 \end{pmatrix}
\end{equation}
follows from oddness in~\eqref{rep:cm-FV}. For the action on
columns we use the sign character on permutations. With $s=(12)$
put
\begin{equation}\label{rep:cm-checked-A}
\begin{aligned}
 (\mathsf S_s F)_\sigma(c)&=F_{\sigma s}(sc),&
 \mathcal A_1(v)&=\alpha(v,d)-\beta(v,d)\mathsf S_s,\\
 \alpha(v,d)&=\frac{\Phi(d,v)}{\Phi(v,k)},&
 \beta(v,d)&=\frac{\Phi(d,k)}{\Phi(v,k)} .
\end{aligned}
\end{equation}
On the two orbit values this conjugates the displayed matrix
by $\operatorname{diag}(1,-1)$. In particular $\mathcal A_1(0)=1$.
The minus sign makes the two residues at $d=0$ cancel on germs
whose two values agree there.

Here is a derivation of the coefficients. For a column at
$(z_1,z_2)$ take the line
\[
 \mathcal M_z(u)=
 \mathcal P(u_1,-z_1)\otimes\mathcal P(u_2,-z_2)
                    \otimes\mathcal P(-u_2-z_2,k).
\]
The last factor records the change by $k$ on passing one slot.
By bilinearity the lines of the two coefficients are
\begin{equation}\label{rep:cm-P-lines}
 \frac{\mathcal M_{sz}(u)}{\mathcal M_z(u)}
   =\frac{\mathcal P(d,v)}{\mathcal P(v,k)},\qquad
 \frac{\mathcal M_{sz}(u)}{\mathcal M_z(su)}
   =\frac{\mathcal P(d,k)}{\mathcal P(v,k)} .
\end{equation}
We write quotients for tensor products with the inverse line.
Without the last factor the second ratio would be trivial.
For the diagonal coefficient allow a simple pole only at $v=-k$
in the $v$-curve for generic $d$. Riemann-Roch gives one section
up to scale, and its value at $v=0$ fixes $\alpha$. For the
exchanged coefficient allow a simple pole only at $d=0$ in
the $d$-curve for generic $v$. The same argument with the
opposite residue gives $-\beta$. Thus the marks, the line shift
and the pole conditions determine the normalization.

To see the intertwining, write $T_s F(c)=F(sc)$ without moving
the rows. In this frame $\Delta^{c,\mathrm{op}}_{1,1}=
T_s\Lambda T_s^{-1}$, with conjugation understood on each value
of the map. The operator $\mathsf S_s=P_s^{\rm R}T_s$ commutes
with $\Lambda(P)$ by~\eqref{rep:cm-particle}. The two scalar
coefficients also commute with it since they have period one
in $d$. Consequently
\begin{equation}\label{rep:cm-opR}
 R_{1,1}(v)=T_s\mathcal A_1(v),\qquad
 R_{1,1}(v)\Delta^c_{1,1}(P)
    =\Delta^{c,\mathrm{op}}_{1,1}(P)R_{1,1}(v)
                  \qquad(P\in\mathcal N_2).
\end{equation}
The pullback in $\mathsf S_s$ is essential. For example,
$\Lambda(c_1)=\operatorname{diag}(c_1,c_2)$ rules out an
off-diagonal multiplier in its commutant.

\subsubsection{The commutant in arbitrary rank}
On a permutation-invariant open set of the label cover use
meromorphic columns with all integral translates, or meromorphic
germs on the union of these orbits. For $b\in S_N$ write
$c^b_i=c_{b(i)}$ and
\[
             (\mathsf S_b F)_\sigma(c)=F_{\sigma b}(c^b).
\]
Thus $\mathsf S_b\mathsf S_a=\mathsf S_{ba}$. In addition to
the shifts in the fully split action, allow permutations of
the arguments between different blocks.

\begin{lemma}\label{rep:cm-commutant}
In matrices with meromorphic coefficients and finite support
in the integral shifts and permutations, the commutant of
$\Lambda(\mathcal N_N)$ consists precisely of
\begin{equation}\label{rep:cm-cent}
 \sum_{b\in S_N} f_b(c)\mathsf S_b,\qquad
       f_b(c+h e_j)=f_b(c)\quad(1\le j\le N).
\end{equation}
On the connected cover $\mathbb C^N$, if one also imposes
commutation with $D_2$, each $f_b$ is independent of $c$.
\end{lemma}
\begin{proof}
A term in row $\sigma$ evaluating $F_\rho((c+h\gamma)^b)$
commutes with every $X_i$ only if
\[
       c_{b\rho^{-1}(i)}+h\gamma_{b\rho^{-1}(i)}
                              =c_{\sigma^{-1}(i)}
                              \quad\text{for all }i .
\]
Indeed the finitely many different evaluations can be separated
by polynomial interpolation at a generic point. Hence $\gamma=0$
and $\rho=\sigma b$. Left permutations force independence of the
row and the $Z_i$ force the displayed periods. Conversely these
conditions give commutation with multipliers, translations and
left permutations, hence with every divided difference.
Finally $f_b(c/2)=f_b(c)$ gives periods $h/2^l$ for every
$l\ge0$ in each variable. Meromorphicity implies constancy.
\end{proof}

\subsubsection{Exchange of two blocks}
For $N$ slots the column line is
\begin{equation}\label{rep:cm-P-all}
 \mathcal M_z(u)=\bigotimes_{j=1}^N
    \left(\mathcal P(u_j,-z_j)\otimes
           \mathcal P(-(j-1)(u_j+z_j),k)\right).
\end{equation}
The two ratios in~\eqref{rep:cm-P-lines} persist at every
adjacent pair. In fact if $j-1$ is replaced by $b_j$, the
second ratio is $\mathcal P((b_{i+1}-b_i)(d-v),k)$, forcing
successive differences one for generic $k$. Concatenating
blocks $A,B$ changes the external product by
$\mathcal P(-|A|\sum_{j\in B}(u_j+z_j),k)$.
For three blocks both parenthesizations add the sizes of all
preceding blocks to the offset of each slot.

For a fixed block, descent of the line under permutations of
its $u$-coordinates requires equality of their Picard classes
$\lambda_j=-z_j-(j-1)k$. Indeed restriction to the individual
coordinate curves gives necessity and the external product
of identical lines descends to the symmetric power. We obtain
the strings
\begin{equation}\label{rep:cm-string}
                  z_i-z_{i+1}=k\quad\text{within a block}.
\end{equation}
Choose lifts satisfying these equalities. When blocks $A,B$
change places their common Picard parameters change by
\[
       (\lambda_A,\lambda_B)\longmapsto
       (\lambda_B+|A|k,\lambda_A-|B|k).
\]
Thus the spectral difference at their boundary is
$\lambda_B-\lambda_A+k$. This formula incorporates the shift
of the origin of the slot count.

\begin{theorem}\label{rep:cm-exchange}
Use generic $k$, the strings~\eqref{rep:cm-string} and generic
differences between marks in different blocks. To exchange
neighboring blocks $A,B$ move their slots past one another
preserving each internal order. At every crossing apply
\eqref{rep:cm-checked-A} with the two current marks and the
corresponding adjacent slots, then exchange the marks.
The product $\mathcal A_{A,B}$ is independent of the reduced
word. It takes the ordered particle module for $\pi$ to that
for the exchanged list $\pi'$ and is inverted by the return
exchange. Write $b$ for the permutation taking new slots to
their old indices and $T_b$ for pullback from the new variables
to the old by $c\mapsto c^b$. Then
\begin{equation}\label{rep:cm-fused}
 \begin{aligned}
 R_{A,B}&=T_b\mathcal A_{A,B},&
 \Delta^{c,\mathrm{op}}_\pi(P)&=T_b\Delta^c_{\pi'}(P)T_b^{-1},\\
 R_{A,B}\Delta^c_\pi(P)&=\Delta^{c,\mathrm{op}}_\pi(P)R_{A,B}
 &&(P\in\mathcal N_N).
 \end{aligned}
\end{equation}
The checked exchanges satisfy the braid relations for blocks
and the two hexagon identities for concatenation, with the
marks transported at every step. For a concatenation to be a
single fused block its combined marks must form a string.
\end{theorem}
\begin{proof}
First split completely. Each crossing belongs to
\eqref{rep:cm-cent}. On a free orbit the operators are the
matrices of Proposition~\ref{rep:cm-felder-thm} conjugated by
the signs of the words. They obey the spectral braid relations
and unitarity. Disjoint crossings commute. This proves word
independence and inversion, with the first crossing acting
on the right in the product of operators.

Identify the module for $\pi$ with the subspace fixed by
$\mathsf S_a$, $a\in G_\pi$. Explicitly extend its column by
$F_{\sigma a}(c)=F_\sigma(c^{a^{-1}})$ for each standard
representative $\sigma$. For a word $f(c,U)w$ the full row
$\sigma$ acts by $\sigma^{-1}f$ on the entry $w^{-1}\sigma$.
Writing $w^{-1}\sigma=\rho a$ gives the operator
$(\sigma^{-1}f)a^{-1}$ on entry $\rho$, precisely
\eqref{rep:cm-particle}. This construction uses the right
action, independently of the left spherical idempotent.

At an internal simple reflection $s_i$ we have
\[
 \mathcal A_i(k)=
 \frac{[k][d+k]}{[2k][d]}(1-\mathsf S_{s_i}).
\]
Its kernel is the invariant subspace for that reflection.
For example, with $z_1-z_2=k$ and $w=z_2-z_3$ the braid identity
\[
 \mathcal A_2(k)\mathcal A_1(k+w)\mathcal A_2(w)
   =\mathcal A_1(w)\mathcal A_2(k+w)\mathcal A_1(k)
\]
carries the first kernel to the second. In general slide one
internal crossing through the block exchange. Both words
give the same permutation, each crossing the same pairs once.
The internal operator on the target therefore annihilates
the image of its source kernel. Intersect these kernels and
apply the same argument to the inverse. This proves restriction
to the required modules. Commutation on the full space gives
$\mathcal A_{A,B}\Delta^c_\pi(P)=
\Delta^c_{\pi'}(P)\mathcal A_{A,B}$, proving~\eqref{rep:cm-fused}.
Crossing a concatenation in one step or crossing its two parts
successively gives two reduced words for the same shuffle.
This proves both hexagons, and the same argument on three
blocks gives the braid relation.
\end{proof}

The spacing is visible even without the line bundle. For a
$2+1$ split put $v=z_1-z_3$, $w=z_2-z_3$ and evaluate on the
orbit of $(-v,k-v,0)$. On the column supported with value one
on $123,213$ let $F$ be the output of
$\mathcal A_1(v)\mathcal A_2(w)$. Since
$\beta(v,-k)=\alpha(v,-v)=0$,
\[
 F_{123}-F_{132}=\alpha(v,-k)\alpha(w,k-v)
              =\frac{[k][w+k-v]}{[v+k][w+k]} .
\]
The target invariance thus forces $v-w=k$ on the elliptic curve.

Fusion by strings occurs for elliptic quantum groups in
\cite[Proposition~5.1]{CMRFVR}. There is also a direct
comparison with the elliptic Demazure-Lusztig operators of
\cite[(10)]{RepCMLZZ}. On the cover conjugate by
\[
 B(u)=e^{\pi i(N-1)\sum_j u_j}\prod_{i<j}[u_i-u_j+k].
\]
This multiplier has period one in every $u_j$ and
$B(s_i u)/B(u)=-[d-k]/[d+k]$. In $B^{-1}\mathcal A_i(v)B$
the reflection coefficient becomes $[v][d-k]/([v+k][d])$.
These are their two coefficients for root coordinate $d$,
dual coordinate $v$ and parameter $k$, with their outer dual
reflection recording the exchange of marks. The point here
is the action on the shuffle modules of~\eqref{rep:cm-particle}.

\subsubsection{The two periods and simultaneous dilations}
The coefficients in~\eqref{rep:cm-P-lines} are global meromorphic
line maps. When $u=c/h$, the action of $c$ uses logarithmic
lifts. In particular one cannot replace the lifts by a nonzero
finite-dimensional generic fiber over the $u$-curve with a
linear action over its function field. The period-one shift
would be linear over that field and $U_i c_i U_i^{-1}=c_i+h$
would contradict invariance of the trace.

With particle names fixed, $D_n$ takes the exchange at $d$
to the one at $d/n$. More precisely, write
$\mathcal A_i^{(n)}$ for~\eqref{rep:cm-checked-A} with this
replacement. Then
\[
 D_n\mathcal A_i(v)=\mathcal A_i^{(n)}(v)D_n,\qquad
 [\mathcal A_i^{(n)}(v),\Lambda(\delta_n P)]=0.
\]
Indeed the translated labels now differ by multiples of $n$.
Negative $n$ reverses the chamber as in~\eqref{rep:cm-wall-J}.
Globally the formula uses the cover $[n]\widetilde u=u$.
The biextension identity
$([n]\times1)^*\mathcal P\simeq\mathcal P^{\otimes n}
\simeq(1\times[n])^*\mathcal P$ is compatible with compositions.
For $|n|>1$ one cannot in general forget the division point.
The ratio of the products of diagonal and off-diagonal entries,
\[
     \frac{[k]^2[d+v][d-v]}{[v]^2[d+k][d-k]},
\]
is unchanged by diagonal changes of source and target frames.
Its generic pole set in the divided coordinate consists of
$\pm k$ and is not preserved by translation by $1/n$.

There is also a precise compatibility with the change of
basis~\eqref{rep:cm-K}. Take the direct sum over chambers of
free columns over their respective completed shift rings.
Matrices act on the left. In the component $\mathfrak c$,
$\mathsf S_b$ takes the column in $b^{-1}\mathfrak c$ and
relabels both $c$ and $U$. Write $K$ for the diagonal family
of $K_{\mathfrak c}$. By Section~\ref{rep:cm-walls},
\[
 (K_{b^{-1}\mathfrak c})_{\sigma b,\rho b}(c^b,U^b)
       =(K_{\mathfrak c})_{\sigma,\rho}(c,U),\qquad
                  \mathsf S_b K=K\mathsf S_b .
\]
Period-one coefficients commute with every integral shift,
so $\mathcal A_i K=K\mathcal A_i$. The same holds for
$\widehat K$ coefficientwise in $\omega$ by shuffle covariance
of the dressing. Thus the exchange also intertwines the
fully split spectral action in the chamber realization.
In the dilated image $\mathcal A_i^{(n)}$ commutes with
$\delta_n K$. In particular, writing $J_n$ in the moving
chambers of~\eqref{rep:cm-wall-J}, and using $\delta_n$ on the
input in $\mathfrak c^n$ to define $D_n$ in $\mathfrak c$, we have
\[
 K^{-1}D_n K=J_nD_n,\qquad
 (J_nD_n)\mathcal A_i(v)=
        J_n\mathcal A_i^{(n)}(v)D_n .
\]
All products here are compositions between the indicated
cones. This does not multiply two opposite expansions of a
pole inside a single cone.

\begin{corollary}\label{rep:cm-extra-label}
The exchanges admit a realization compatible with all dilations
simultaneously and with both changes of lift of
Corollary~\ref{rep:46-two-periods} on a module with independent
elliptic labels $y_1,\ldots,y_N$. The specialization $y_i=u_i$
on the cover is compatible with integral particle shifts.
It is generically lost under the second period and under dilation.
\end{corollary}
\begin{proof}
Use~\eqref{rep:cm-P-all} in $y$ instead of $u$, and let
$\mathsf S_b$ permute $y$ together with $c$ and the rows.
Take $d=y_i-y_{i+1}$ in the coefficients. The particle shifts
and dilations act on $c$ alone. On row $\sigma$ use
$G_{\sigma^{-1}\ell}$ and $Q_{\sigma^{-1}p}$ as in
\eqref{rep:46-G} and Corollary~\ref{rep:46-two-periods}.
Every simultaneous permutation commutes with these diagonal
actions by permutation covariance of the scalar formulas.
The coefficients now commute with them as well. The proof of
Theorem~\ref{rep:cm-exchange} applies with internal permutations
on both sets of variables. On the diagonal an integral shift
changes $u_i$ by a period with trivial multiplier. In contrast
$G_\ell$ translates the labels by $(k-1)\ell$, and dilation
changes them to $u/n$. Neither operation fixes the diagonal
in general. Lemma~\ref{rep:cm-commutant} explains why a fixed
$d$-dependent coefficient on the original module cannot have
this simultaneous dilation symmetry.
\end{proof}

\subsubsection{The obstruction on the stable spherical algebra}
An ordinary universal $R$ would be an invertible element of
a completed tensor product satisfying
$R\Delta(P)=\Delta^{\mathrm{op}}(P)R$ together with
\[
 (\Delta\otimes\mathrm{id})R=R_{13}R_{23},\qquad
 (\mathrm{id}\otimes\Delta)R=R_{13}R_{12}.
\] We test the first requirement for
Theorem~\ref{rep:cm-stable-cop}. The coproduct on the centrally
extended algebra of \cite[Theorem~7.9]{Oval7SV} is a separate
question.

First evaluate in ranks $(1,1)$ and put $X=Y_1$, $Y=Y_2$,
$x=Y/X$. The flip reverses the cone. Subtract the two lists of
coefficients in~\eqref{rep:cm-stable-H} as formal distributions,
\begin{equation}\label{rep:cm-delta}
 \begin{aligned}
 (\Delta-\Delta^{\mathrm{op}})\mathsf H(\omega)
 &=g(g-h)\sum_{m>0}m(x^m-x^{-m})\\
 &=g(g-h)x\partial_x\delta(x),\qquad
                 \delta(x)=\sum_{m\in\mathbb Z}x^m .
 \end{aligned}
\end{equation}
The entire difference occurs at order zero in $\omega$. The
two expansions of $x/(1-x)^2$ have the same meromorphic
continuation and different Laurent coefficients.

\begin{theorem}\label{rep:cm-no-R}
Suppose $h\ne0$ and $g(g-h)\ne0$. Neither of the two one-sided
completions of Section~\ref{rep:cm-stable} contains an invertible
intertwiner of $\Delta$ and $\Delta^{\mathrm{op}}$ with equality
of the formal coefficients. The obstruction holds in every
pair of positive ranks. After meromorphic continuation on
disjoint supports the spherical restrictions coincide under
the flip. In the local ordered target of~\eqref{rep:cm-fact}
the shuffle relabeling is the unique intertwiner up to a
scalar on each connected chart.
\end{theorem}
\begin{proof}
We test the intertwining identity first on elements whose two
images coincide and have finite support in the grading. For a candidate in either cone these tests still apply if the
identity is read in a larger space retaining Laurent coefficients
and the usual multiplication by finite expressions. In ranks $(1,1)$ commutation with
$\mathsf I_1$ forces total degree zero. In one cone a coefficient
of the proposed intertwiner has the form
$\sum_{j\ge J}x^j r_j(E_1,E_2)$, with $r_j$ polynomial in the
Euler operators. In its commutator with $X+Y$ the leading
coefficient forces $r_J$ to be independent of $E_1$.
The corresponding test with $X^{-1}+Y^{-1}$ gives independence
of $E_2$. Subtract the leading multiplier and repeat.
Commutation with the common image of $[\mathsf H,p_1]$ now
implies $(Y-X)x\partial_x R=0$, hence $R$ is constant in $x$.
Such a unit cannot remove~\eqref{rep:cm-delta}.

For blocks $A,B$ the same degree argument writes each
$\omega$-coefficient as $\sum_{j\ge J}R_j$ of bidegrees
$(-j,j)$. Each term is a finite-order differential operator
on the regular block charts. For $m>0$ take the outermost
bidegree in the two commutators with the primitive power sums
$p_m,p_{-m}$. It gives
\[
             [R_J,p_m^A]=[R_J,p_{-m}^B]=0.
\]
The first $|A|$ positive and $|B|$ negative power sums in the
respective blocks have invertible Vandermonde Jacobians off
their diagonals. The principal symbol in positive order would
therefore have all momentum derivatives zero. Thus $R_J$ is
multiplication, and subtraction and induction give this for
every $R_j$. No common bound on their differential orders
is needed.

In the ordinary differential convention the first-order part
of the common image of $[\mathsf H,p_m]$ is
$-h^2 m\sum_iY_i^m E_i$. The interaction is a multiplier and
drops out. Apply the same two outermost-degree tests to these
commutators. The two Vandermonde matrices now kill all derivatives
of the leading multiplier and then of each successive one.
Hence the candidate is scalar. In the other cone exchange
the roles of the blocks. The difference of the two Hamiltonians
is the sum of~\eqref{rep:cm-delta} over mixed pairs. Its
bidegree $(-1,1)$ is $g(g-h)p_{-1}^A p_1^B\ne0$.
This proves the obstruction without assuming that arbitrary
products of bilateral distributions exist.

Finally addition of divisors is symmetric. After identifying
the block coordinates, the formula with the sheet idempotent
in Theorem~\ref{rep:cm-geom} identifies the entry $(\sigma,\tau)$
with the entry $(\sigma b,\tau b)$ for the exchanged blocks.
This gives the shuffle relabeling and becomes the identity on
the spherical corner. Removing this relabeling from any local
intertwiner gives an element of the center of the full matrix
algebra by surjectivity in~\eqref{rep:cm-fact}. At distinct points
the center is locally constant, as seen by commuting with
functions and derivatives. Restriction to this dense open set
is faithful, giving the assertion also at internal collisions.
\end{proof}

\subsubsection{An intertwiner on Bloch waves by re-expansion}
\label{rep:cm-reexpansion}
We can implement the change of expansion in a representation.
For two particles take the two summands
$Y_1^{u_1}Y_2^{u_2}f(Y)$ and $Y_1^{u_2}Y_2^{u_1}g(Y)$ with
rational coefficients having poles only at zero and at the
diagonal. A turn of $Y_i$ about zero on the logarithmic cover
gives the character $e^{2\pi i u_j}$ on a summand with exponent
$u_j$ in that slot. Thus a period-one function of $E_1-E_2$
acts by its values at $d,-d$, with no choice of an integer lift.
An exchange of the two $Y$'s also exchanges these characters.
For the interaction the required change with $x=Y_2/Y_1$ is
\[
       \sum_{m>0}m x^m\ \longmapsto\
       \frac{x}{(1-x)^2}\ \longmapsto\
       \sum_{m>0}m x^{-m}.
\]
We retain the rational function between the two expansions.
For example, on the first summand the exchange followed by
the flip sends the expansion at $x=0$ to the expansion at
$x=\infty$ of
\[
 \alpha(v,d)Y_1^{u_2}Y_2^{u_1}f(Y_2,Y_1)
       -\beta(v,-d)Y_1^{u_1}Y_2^{u_2}f(Y_1,Y_2).
\]
The second term uses $-d$ because the reflection acts first.

Take $u_i$ pairwise distinct modulo $\mathbb Z$ and avoid the
poles of the exchange. Keep additive lifts fixed for expansion
in $\omega$. The common fractional powers in the theta ratios
cancel. For every rank put
\begin{equation}\label{rep:cm-Bloch-space}
 \mathcal V_u=
 \bigoplus_{a\in S_N} Y^{u^a}
 \mathbb C\big[Y_1^{\pm1},\ldots,Y_N^{\pm1},
                    (Y_i-Y_j)^{-1}_{i<j}\big][[\omega]] .
\end{equation}
Allow meromorphic parameters in the coefficients. Denote
permutation of $Y_i,Y_{i+1}$ on this space by $s_i^Y$.
Let $\iota_\pi$ expand the rational part in successive block
ratios in the order of $\pi$, retaining internal rational
coefficients. On mixed poles this means expanding
$(1-Y_j/Y_i)^{-1}$ geometrically for $i$ earlier than $j$.
Equivalently scale successive blocks by
$1,t_1,t_1t_2,\ldots$ and expand in the $t_i$ at zero, leaving
the Bloch monomials outside the expansion. This map is injective
since a rational function is determined by its Laurent expansion.

\begin{proposition}\label{rep:cm-Bloch-R}
On~\eqref{rep:cm-Bloch-space} use the adjacent operators
\[
 \mathcal B_i(v)=
  \alpha(v,E_i-E_{i+1})-\beta(v,E_i-E_{i+1})s_i^Y ,
\]
where the functions of the Euler operators mean the above
monodromy multipliers. Form $\mathcal B_{A,B}$ with the marks
of Theorem~\ref{rep:cm-exchange}. On the image of
$\mathcal V_u^{G_\pi}$ under $\iota_\pi$ the operator
\begin{equation}\label{rep:cm-Bloch-exchange}
        T_b\,\iota_{\pi'}\,\mathcal B_{A,B}\,\iota_\pi^{-1}
\end{equation}
intertwines the two rank evaluations of the stable coproduct
and its opposite. Here $T_b$ reorders the target $Y$ variables
back to their original names. The checked operators, with
$T_b$ omitted, obey inversion, the braid relations and both
concatenation identities on these images.
\end{proposition}
\begin{proof}
Use the ordinary differential convention, or equivalently
right modules for the opposite action. The rank action before
expansion is by symmetric differential operators preserving each
Bloch summand. This follows on the
generators $p_m,\mathsf I_1,\mathsf H(0)$ from the rational
pair potential, and then coefficientwise by
Theorem~\ref{rep:cm-stable-cop}. In particular it commutes both
with the monodromy multipliers and with $s_i^Y$. The latter
permutes the multipliers by swapping their slots. Thus the
same crossed product calculation as in
Theorem~\ref{rep:cm-exchange} applies. Explicitly the rational
factor of the summand $Y^{u^a}f_a(Y)$ can be written in the
variables $(Y_{a^{-1}(j)})_{j=1}^N$. In these variables the permutation
just moves the summand index from $a$ to $as_i$. Therefore
the checked operators have the same two-color matrices, and
the kernel at $v=k$ imposes invariance under $s_i^Y$.
The products carry $\mathcal V_u^{G_\pi}$ onto
$\mathcal V_u^{G_{\pi'}}$.

On either side $\iota$ carries the rational action to the
corresponding block expansion by the proof of
Theorem~\ref{rep:cm-stable-cop}. Euler differentiation commutes
with this expansion, including the exponent on the monomial.
Conjugating the intertwining relation by these two embeddings
and reordering the target proves~\eqref{rep:cm-Bloch-exchange}.
In a sequence of checked exchanges each intermediate expansion
cancels with its inverse, giving the stated identities.
\end{proof}

Here the inverse expansion is defined only on the indicated
image. General formal chamber series need not be expansions
of rational coefficients. The marked exchanges give a uniform
construction on these modules. Theorem~\ref{rep:cm-no-R}
explains why they cannot come from an ordinary universal
element of the stable tensor product in either chamber.

%% file: sections/rep-46-hopf.tex
\subsection{A dynamical Hopf algebroid with chamber translations}
\label{rep:cm-hopf}
We give a universal version of~\eqref{rep:cm-Bloch-exchange}
in an enlarged algebra. There are three choices involved.
We allow duals of the marked color spaces, retain the starting
position of a block in the list of slots, and keep Taylor
coefficients on the diagonals separately from the coefficients
off them. The resulting $R$ is a meromorphic tensor between
the two orders of a dynamical tensor product. In particular,
the two tensor products have different balancing rules.
The construction works for every finite number of colors.
To recover the sector of $N$ distinct colors one takes at least
$N$ colors. We do not need an infinite dualizable color space.

In the formulas for the universal tensor the elliptic curve is
fixed and the coefficients are meromorphic. For the comparison
with the formal particle actions use the expansions in $\omega$
of the specified crossings, at fixed additive lifts. Equivalently
one can perform the construction over meromorphic functions of
the heights with formal Laurent coefficients in $\omega$.
We make no expansion assumption on arbitrary natural families
defined at a fixed curve.

The three coproducts used here have different domains of
definition. The following table specifies how to test their values.

\par\smallskip
\begingroup
\small
\setlength{\tabcolsep}{4pt}
\renewcommand{\arraystretch}{1.12}
\noindent\begin{tabularx}{\linewidth}{@{}>{\raggedright\arraybackslash}p{.26\linewidth}
   >{\raggedright\arraybackslash}X >{\raggedright\arraybackslash}X@{}}
\toprule
Algebra & Tensor product & Tests \\
\midrule
Stable spherical $\mathbf{SH}[[\omega]]$
(Theorem~\ref{rep:cm-stable-cop})
 & Completion with upper bounds on the degrees to the left of
   each cut
 & All block ranks at fixed $\omega$-order and multidegree \\
\addlinespace
Dynamical $\mathcal U$
(Theorem~\ref{rep:cm-reconstruct})
 & Balanced over $M_{\mathfrak h}$ by the moment maps,
   completed in each outer bidegree
 & Finite rectangles of entries on pairs of marked words,
   retaining meromorphic coefficients \\
\addlinespace
Particle $\mathcal J$
(Lemma~\ref{rep:cm-jet-hopf} and Theorem~\ref{rep:cm-jet-eval})
 & Joint Taylor coefficients across the legs, at bounded
   length and differential orders
 & Finite jets at ordered tuples including repeated centers.
   The spherical action is compared at distinct centers \\
\bottomrule
\end{tabularx}
\endgroup
\par\smallskip
\subsubsection{The change of expansion for two particles}
A chamber is an ordering of the two variables. Give each
singleton a copy of the integer line with basis $|l\rangle$
and translation $T|l\rangle=|l+1\rangle$. On a pair of
successive slots the operator
\[
      T\otimes T^{-1}:\quad |l,l+1\rangle\longmapsto |l+1,l\rangle
\]
exchanges their order with the particle names held fixed.
An offset is an integer recording the position of a slot.
To represent this operation on a rational coefficient $f(x)$,
$x=Y_2/Y_1$, use the expansion at zero on the first copy and
the expansion at infinity on the second. For instance
\begin{equation}\label{rep:cm-offset-two}
 |0,1\rangle
 \sum_{j>0}j x^j
 \ \longmapsto\
 |1,0\rangle
 \sum_{j>0}j x^{-j}
 \qquad\left(f(x)=\frac{x}{(1-x)^2}\right).
\end{equation}
In the common rational frame the translation leaves $f$ fixed.
Its expression in the two expansion frames is
$\iota_{21}\iota_{12}^{-1}$. The inverse is defined on the
image of the rational functions. Both copies occur in the
representation. No identity between the two series is imposed.

The same calculation for colors uses the checked matrix
of~\eqref{rep:cm-checked-A}. A difficulty arises as soon as
we allow a dual strand. Let $V(z)$ have letters $1,\ldots,m$
of weights $e_1,\ldots,e_m$, the standard basis of $\mathbb Z^m$.
Use $\lambda$ for the incoming dynamical variable in this
construction. A letter of weight $p$ changes it to $\lambda-kp$.
On $V(z_1)V(z_2)$ use the two-by-two matrix
\[
 \begin{pmatrix}
 \alpha(v,d)&-\beta(v,d)\\
 -\beta(v,-d)&\alpha(v,-d)
 \end{pmatrix},
 \qquad d=\lambda_a-\lambda_b,\quad v=z_1-z_2
\]
on $ab,ba$ for $a\ne b$, and the identity on $aa$.
Denote this checked crossing by $C$, writing $C_{ab}^{cd}$
for input $ab$ and output $cd$. An overbar on a letter
will mean the corresponding dual letter.

\begin{lemma}\label{rep:cm-dual-matrix}
The crossing of $V(z_1)$ with the left dual of $V(z_2)$
compatible with evaluation is uniquely determined at generic
parameters. Its coefficients are
\begin{equation}\label{rep:cm-mate}
 C_{i\bar j}^{\bar x y}=(M^{-1})_{ji,xy},\qquad
 M_{xy,rs}=C_{yr}^{xs}(v,\lambda+k e_x).
\end{equation}
For $m>1$ this prescription cannot be regular at $v=0$.
\end{lemma}
\begin{proof}
Move the first letter through a dual letter and then a letter
before evaluating the last pair in the original order.
The resulting equation is
\[
       \sum_{x,y} C_{i\bar j}^{\bar x y}M_{xy,rs}
                       =\delta_{jr}\delta_{is}.
\]
The shift has the plus sign because the preceding dual has
weight $-e_x$. For $x\ne y$ the only entry in row $xy$ is
$-\beta(v,\lambda_x-\lambda_y+k)$ in column $xy$. On the
diagonal pairs the remaining matrix and its determinant are
\begin{align*}
 M_{xx,rr}&=\frac{\Phi(\lambda_x-\lambda_r+k,v)}{\Phi(v,k)},\\
 \det(M_{xx,rr})_{x,r=1}^m
 &=\frac{[v]^{m-1}[v+mk]}{[v+k]^m}
    \prod_{x<r}
      \frac{[\lambda_x-\lambda_r]^2}
           {[\lambda_x-\lambda_r+k][\lambda_x-\lambda_r-k]} .
\end{align*}
The second formula is the Frobenius determinant
\cite[Corollary~4.7]{RepCMFrob} with the two lists
$\lambda_x+k$ and $-\lambda_r$. For $m=2$ the diagonal block
has determinant $[v][v+2k][d]^2/([v+k]^2[d+k][d-k])$.
At zero the whole matrix $M$ has rank one. The evaluation
equation then has no solution for all inputs.
\end{proof}

\subsubsection{The dynamical tensor product}
Let $M_{\mathfrak h}$ be the field of meromorphic functions
of $\lambda$, with $T_p f(\lambda)=f(\lambda+kp)$.
The translations $T_p$ of functions are independent of the
integer translation $T$. Take finite free left
$M_{\mathfrak h}$-modules with a weight basis. On a vector of
weight $p$ the right action of $f$ is multiplication by $T_{-p}f$.
Take the tensor product of these bimodules over $M_{\mathfrak h}$.
Thus on a word $a_1\cdots a_N$ the $i$th crossing uses
\begin{equation}\label{rep:cm-color-prefix}
 \lambda^{(i)}=\lambda-k\sum_{j<i}e_{a_j},\qquad
 d=\lambda^{(i)}_{a_i}-\lambda^{(i)}_{a_{i+1}}
                    \quad(a_i\ne a_{i+1}).
\end{equation}
This is the path tensor product, compare
\cite[\S2.6]{RepCMFR}. On distinct letters it gives exactly
the previous differences.

For example, suppress the shifts and take the $112,112$ entry
of $C_1(v)C_2(v+w)C_1(w)-C_2(w)C_1(v+w)C_2(v)$.
With $d=\lambda_1-\lambda_2$ it is
\[
 \alpha(v+w,d)\big(1-\beta(v,-d)\beta(w,d)\big)
                      -\alpha(v,d)\alpha(w,d).
\]
At $d=-k$, $v=k$ this is $-[w]/[w+2k]$. Thus the failure is
already visible with two colors and three slots.

\begin{proposition}\label{rep:cm-rigid}
With~\eqref{rep:cm-color-prefix} the crossings obey unitarity and
the spectral braid relations on all words. For a string of
length $r$ the common kernel of its internal crossings at
$v=k$ has dimension $\binom mr$. Crossings between two lists
extend meromorphically to words of iterated duals when the
relative spectral shift of the two lists is generic.
\end{proposition}
\begin{proof}
Use the dynamical Yang-Baxter equation of
\cite[\S2]{CMRFVR}. Before transposition move the three slot
permutations in the product of checked matrices to the left.
The remaining three factors on one side have dynamical
arguments $\lambda,\lambda-k h^{(2)},\lambda$ in the order
$23,13,12$, where $h^{(2)}$ is the weight in the second slot.
On the other side the arguments in order $12,13,23$ are
$\lambda-kh^{(3)},\lambda,\lambda-kh^{(1)}$.
Taking the transpose reverses the order, and conjugating by
$(-1)^{\operatorname{inv}(a)}$, with $\operatorname{inv}(a)$
the number of inversions of the word, supplies our signs.
This is precisely the checked relation with each crossing
evaluated after its prefix. A preceding word just translates
all the incoming arguments. Unitarity follows on each pair.
At $v=k$ the two unequal entries must have equal coefficients
in a kernel vector, whereas an adjacent repeat has zero
coefficient. Adjacent exchanges bring any two repeats together.
This leaves one vector per $r$-element subset.

Use separate formal objects for all iterated duals, with
$V(z)^{[0]}=V(z)$ and $V(z)^{[j+1]}$ left dual to
$V(z)^{[j]}$ for $j\in\mathbb Z$. The weights change sign.
Evaluation and coevaluation are the basis contraction and the
sum over the paired basis, in the orders $X^\vee X$ and
$XX^\vee$, respectively. They satisfy the triangle identities
over the indicated field. To pass a crossing through a cup or
cap take its mate, the map obtained by these contractions.
When a crossing must be inverted use the inverse of the
corresponding matrix, as in~\eqref{rep:cm-mate}. These inverses
exist meromorphically at every finite stage. Indeed at $k=0$
and generic differences the initial crossing is the signed
flip, with sign $-1$ on distinct letters and $1$ on equal
letters. Its successive dual crossings are again signed flips.
Thus every determinant required at any fixed stage is generically
nonzero. Taking mates in the two different letters commutes
by contraction of separate indices. The triangle identities
recover the original map upon undoing a bend. Applying these
invertible operations to the braid and inverse identities
proves the corresponding identities on the dual words.
\end{proof}

\subsubsection{Reconstruction and the antipode}
We specify the completion since the distinction between a
pairing and a universal tensor is important here.
Hartwig constructs a regularized cobraiding on the elliptic
matrix bialgebroid and an antipode after determinant localization
\cite[Corollary~7.7 and Theorem~7.14]{RepCMHartwig}.
We use the moment-map conventions of that work and compare with
the restricted dual of \cite[\S3]{RepCMRos}. Our construction
uses the following concrete category and does not identify its
dual with a particular determinant localization.

Let the objects be the marked words of
Proposition~\ref{rep:cm-rigid}. Take the tensor category of
maps generated by identities, evaluation, coevaluation and all
the oriented crossings of Proposition~\ref{rep:cm-rigid} and
their inverses wherever the respective matrices are finite.
Include the noninvertible fundamental crossings at $v=k$
without inverses. Take linear combinations over constants
invariant under the translations. Relations are equalities of
the resulting maps. Simultaneous translation of the marks is
a tensor functor $\sigma_s$ because all coefficients depend
only on differences. Write $F$ for the functor to the above
bimodules. A morphism is weight preserving, and its entries can
depend on $\lambda$. We allow the empty word. Taking the rigid
closure includes the dual maps of all morphisms.

For $\alpha,\beta\in\mathbb Z^m$ let $\mathcal U_{\alpha\beta}$
consist of natural families of difference operators on $F$.
Here the Greek indices denote degrees. On an input column $f$
they have the form
\begin{equation}\label{rep:cm-nat}
 (a_X f)_i(\lambda)=\sum_j a^X_{ij}(\lambda)
                              f_j(\lambda-k\alpha),\qquad
 a^X_{ij}=0\quad\text{unless}\quad
             \beta=\alpha+p_j-p_i ,
\end{equation}
where $p_i$ denotes the weight of the basis vector $i$ of $F(X)$.
Naturality means $a_Y f=f a_X$ for each morphism $f:X\to Y$,
including the shift on the entries of $f$. Use composition and
the direct sum of the homogeneous spaces. The two moment maps
act on row $i$ by $f(\lambda)$ and $f(\lambda-kp_i)$.
They satisfy $\mu_l(f)a=a\mu_l(T_\alpha f)$ and
$\mu_r(f)a=a\mu_r(T_\beta f)$.

\begin{theorem}\label{rep:cm-reconstruct}
These families form a topological $\mathfrak h$-Hopf algebroid
with complete homogeneous components. Retain the algebraic
direct sum in the outer bidegrees. A test specifies finitely
many objects and matrix entries, retaining their full meromorphic
coefficients. Complete the balanced tensor product by its
images on finite tests in the two independent words, allowing
all intermediate degrees that occur on each pair. The structure
maps are
\begin{equation}\label{rep:cm-path-cop}
 \begin{aligned}
    (\Delta a)_{X,Y}&=a_{XY},& \varepsilon(a)&=a_{\varnothing},\\
    (Sa)^X_{ij}(\lambda)&=
       a^{X^\vee}_{j^\vee i^\vee}(\lambda-kp_i+k\alpha),&
    Sa&\in\mathcal U_{-\beta,-\alpha}.
 \end{aligned}
\end{equation}
The last row gives the coefficient of $T_\beta$. The counit
takes values in difference operators of the dynamical variable.
\end{theorem}
\begin{proof}
We first verify that the coproduct takes values in the specified
tensor product. For intermediate degree $\gamma$ use
$a\in\mathcal U_{\alpha\gamma}$ and
$b\in\mathcal U_{\gamma\beta}$. The entry of $a\otimes b$
in row $ir$ and column $js$ is
\[
             a^X_{ij}(\lambda)b^Y_{rs}(\lambda-kp_i)
                        \quad\text{times } T_{-\alpha}.
\]
Thus $\mu_r(f)a\otimes b=a\otimes\mu_l(f)b$.
Set $\eta=\lambda-kp_i$. The incoming argument for the second
factor is $\lambda-k\alpha-kp_j=\eta-k\gamma$.
Consequently a family natural in the two words separately
has, for fixed entries in the second word, the first naturality
equations in the coordinates $a^X_{ij}(\eta+kp_i)$. With the
first entries fixed it has the second equations in $\eta$.
These equations are linear over the common field in $\eta$.
On a finite rectangular test let $L,R$ be the images of the
two entire spaces of natural families. Each column belongs
to $L$ and each row to $R$. The intersection of these two
matrix spaces is $L\otimes R$, by extending bases. This
proves the tensor assertion upon passing to all tests. The
intermediate degree is forced by $i,j$, so every evaluation
has only finitely many summands. This argument also applies
to three or more independent words.

The product rule follows from the incoming argument just
computed. Associativity of concatenation gives coassociativity
and the empty word gives both counit axioms. For a morphism
$f$ the transposed entry of its dual is
$f_{ij}(\lambda+kp_i)$ by evaluation. This proves naturality
of $Sa$ by applying naturality on the dual words. Reversing
the two indices in a product and using the weight constraint
in~\eqref{rep:cm-nat} gives $S(ab)=S(b)S(a)$ and exchanges
the moment maps. The other dual gives the inverse antipode.

For clarity, the two antipode contractions on a word $X$
are the following finite sums of coefficients, with
$\xi=\lambda-kp_i+k\alpha$,
\begin{align*}
 \sum_l a^{XX^\vee}_{i j^\vee,l l^\vee}(\lambda)
    &=\delta_{ij}\,a^{\varnothing}(\lambda),\\
 \sum_l a^{X^\vee X}_{l^\vee l,i^\vee j}(\xi)
    &=\delta_{ij}\,a^{\varnothing}(\xi).
\end{align*}
They are naturality for coevaluation and evaluation.
In the first contraction the intermediate degree is
$\alpha+p_l-p_i$, so the second coefficient in the tensor
product is evaluated at $\lambda-kp_i$ before taking the
dual index. In the second it is evaluated at $\xi+kp_l$.
In fact on a pure tensor $x\otimes y$ of bidegrees
$(\alpha,\gamma)$ and $(\gamma,\beta)$, the two contracted
coefficients before summing over $l$ are
\[
 x^X_{il}(\lambda)y^{X^\vee}_{j^\vee l^\vee}(\lambda-kp_i),
 \qquad
 x^{X^\vee}_{l^\vee i^\vee}(\xi)y^X_{lj}(\xi+kp_l).
\]
Moving $\mu_r(f)$ on the first leg to $\mu_l(f)$ on the second
multiplies either expression by the same factor on both sides
of the balancing relation, respectively $f(\lambda-kp_i)$
and $f(\xi+kp_l)$. The contractions thus descend to balanced
tensors. For fixed $X,i,j$ they factor through finitely many
entries on $XX^\vee$ and $X^\vee X$, respectively, with the
displayed translations of their full meromorphic coefficients.
This gives continuity and the unique extensions from algebraic
tensors to the finite-test completion. These give $m(1\otimes S)\Delta a=\mu_l(\varepsilon(a)1)$
and $m(S\otimes1)\Delta a=\mu_r(T_\alpha(\varepsilon(a)1))$.
If $\alpha\ne\beta$ the empty component vanishes.
\end{proof}

\subsubsection{The universal spectral tensor}
For clarity we define the tensor in which a universal exchange
takes its values. It acts from $F(X)F(Y)$ to $F(Y)F(X)$ and
is natural in both words. The unrestricted flip of two
bimodules need not respect the balancing. Write $P_p$ for
projection to weight $p$, a natural operator in degree $(0,0)$.

\begin{theorem}\label{rep:cm-path-R}
The checked crossing of $\sigma_s X$ through $Y$ defines an
invertible meromorphic universal tensor $\mathscr R(s)$ in
the following completion, with the inverse in the reverse
order,
\begin{equation}\label{rep:cm-mixed}
 \prod_{q+t=u+p}
    (P_p\mathcal U_{-u,-t}P_q)
        \ \widehat\otimes_{M_{\mathfrak h}}\
    (P_u\mathcal U_{q,p}P_t).
\end{equation}
In this formula $q,t$ are the input weights and $u,p$ the
output weights in the reversed order. Balance by
$\mu_l(f)a\otimes b=a\otimes\mu_r(f)b$.
At each tested pair of words where the crossing is regular we have
\begin{equation}\label{rep:cm-path-naturality}
 \mathscr R_{X,Y}(s)a_{\sigma_s X,Y}
                  =a_{Y,\sigma_s X}\mathscr R_{X,Y}(s)
\end{equation}
where $a_{X,Y}=(\Delta a)_{X,Y}$. The two coproduct identities
in checked order are
\begin{equation}\label{rep:cm-path-hex}
 \begin{aligned}
 \mathscr R_{XY,Z}&=(\mathscr R_{X,Z}\otimes1_Y)
                                  (1_X\otimes\mathscr R_{Y,Z}),\\
 \mathscr R_{X,YZ}&=(1_Y\otimes\mathscr R_{X,Z})
                                  (\mathscr R_{X,Y}\otimes1_Z).
 \end{aligned}
\end{equation}
Here the first word or concatenation is translated by $s$
and every tensor product uses the incoming height.
\end{theorem}
\begin{proof}
On a block of~\eqref{rep:cm-mixed} the rule on pure tensors
is $x\otimes y\mapsto b(y)\otimes a(x)$. In coordinates the
entry from $j l$ to $r i$ is
$b^Y_{rl}(\lambda)a^X_{ij}(\lambda-ku)$. The shift in $b$ is $-kq$
and the shift in $a$ is $+ku$. Thus a coefficient on the input
second vector is evaluated at $\lambda-kq$ and one on the first
at $\lambda$, exactly as required. Conversely, holding the
second indices fixed and using $\eta=\lambda-ku$ gives the
first naturality equation with shift $+ku$. Holding the first
indices fixed gives the second with shift $-kq$. The finite
rectangle argument of Theorem~\ref{rep:cm-reconstruct} identifies
the whole space of such operators with~\eqref{rep:cm-mixed}.
In particular composition with a reverse tensor is defined.
If the reverse factors are $a',b'$ in that order, the ordinary
balanced product has factors $b'a,a'b$.

Cross each strand of the translated word through the other
word once. Proposition~\ref{rep:cm-rigid} gives independence
of the reduced word and inversion. Naturality with the
generating crossings is the braid identity. It holds also
for a finite noninvertible internal crossing at $v=k$ by
specialization, without dividing by that crossing. Naturality
with cups and caps follows from~\eqref{rep:cm-mate} and
its successive duals. Thus the operator belongs to the mixed
completion. The two ways of grouping the same strands give
\eqref{rep:cm-path-hex}. At a regular value the crossing is
a morphism, so naturality of $a$ gives~\eqref{rep:cm-path-naturality}.
\end{proof}

In this statement meromorphic dependence on $s$ is understood
on each finite test, extending the coefficient field before
taking the inverse limit. Indeed the naturality equations for
each fixed morphism are linear over the field in the corresponding
output variable. Applying linear functionals on the extended
field gives the same finite matrix images after scalar extension.
An arbitrary family $a$ need not be meromorphic in its object
labels. Equation~\eqref{rep:cm-path-naturality} is pointwise
at regular values for such families. There is no requirement
of one numerical $s$ regular for all pairs of words.
In particular $s=0$ is allowed on the original generic positive
blocks. Lemma~\ref{rep:cm-dual-matrix} excludes a regular
specialization for every dual pair.

\subsubsection{Translating a chamber inside the algebra}
Write $|p|=\sum_j p_j$, including the negative weights of duals.
Let $e_a$ be the sum of $P_p$ with $|p|=a$. Each word has
constant total weight sum, so these are central projections.
On the empty word only $e_0$ acts. We have
\[
 \Delta e_a=\sum_{b+c=a}e_b\otimes e_c,\qquad
 S(e_a)=e_{-a},\qquad \varepsilon(e_a)=\delta_{a0}.
\]
Adjoin the central invertible translation $T$ of
\eqref{rep:cm-offset-two}, group-like with $S(T)=T^{-1}$.
Allow Laurent polynomials in $T$ separately in each integer
degree. The sums below are finite on every fixed pair of
degrees.

\begin{proposition}\label{rep:cm-offset}
The following normalized twist and triangular tensor implement
the chamber change,
\begin{equation}\label{rep:cm-offset-R}
 \mathcal F=\sum_a e_a\otimes T^a,\qquad
 \mathcal R_{\rm ch}=\mathcal F_{21}\mathcal F^{-1}
     =\sum_{a,b}e_aT^b\otimes e_bT^{-a}.
\end{equation}
The universal exchange on the translated modules is the
tensor~\eqref{rep:cm-mixed} multiplied on the input by
$\mathcal R_{\rm ch}$. Explicitly, in degrees $a,b$ the
checked exchange is
\[
 (x\otimes|l\rangle)\otimes(y\otimes|j\rangle)
 \longmapsto
 \sum_\nu (y_\nu\otimes|j-a\rangle)\otimes
              (x_\nu\otimes|l+b\rangle),
 \qquad \mathscr R(s)(x\otimes y)=\sum_\nu y_\nu\otimes x_\nu .
\]
For a block the offset denotes its start and the translation
acts on all its slots.
\end{proposition}
\begin{proof}
In degrees $a,b,c$ both
$\mathcal F_{12}(\Delta\otimes1)\mathcal F$ and
$\mathcal F_{23}(1\otimes\Delta)\mathcal F$ translate the
three offsets by $0,a,a+b$. This gives the cocycle identity.
The two shifts $b,-a$ of $\mathcal R_{\rm ch}$ are additive
in the opposite degrees. Hence both coproduct identities hold,
and reversing the legs gives its inverse. The twist is central,
so the coproduct itself stays unchanged. All these translations
commute with the dynamical maps. A block of size $a$ has initial
offsets $l,\ldots,l+a-1$. The next block of size $b$ starts
at $l+a$. After translation and exchange their starts are
$l,l+b$. On the Picard parameters $\lambda_j=-z_j-(j-1)k$
of~\eqref{rep:cm-P-all} this gives exactly the changes
$+ak,-bk$ in the new order. Here the Picard parameters of
the blocks are separate from the incoming color variable.
\end{proof}

We use logarithmic frames for $T$. Changing the offset of
a single slot by one tensors its line by
$\mathcal P(-u-z,k)$. The corresponding change of frame is
meromorphic, using $\Phi(-u-z,k)$. The line ratios of
\eqref{rep:cm-P-lines} already include the offset in the
displayed crossing. One should not multiply its coefficients
by a second copy of this factor.

\subsubsection{A Hopf algebra of particle operators with Taylor data}
The color algebra accounts for the two entries of each crossing.
We now include the particle operators. The problem with inverting
every mixed difference at the outset is visible for one variable
and its dual. In a contragredient pair the primitive $p_1$ acts
by $Y-X$. Evaluation to the unit must kill its image. If $Y-X$
is invertible on the whole pair, that evaluation is zero.
Thus we keep the diagonal before taking the disjoint restriction.

There is also an obstruction in the opposite direction.
For $h\ne0$ and $g(g-h)\ne0$, Theorem~\ref{rep:cm-collision-obstruction}
rules out a unital action of the stable spherical algebra by
finite-order differential operators with regular matrix coefficients
on the full ordered formal germs of positive finite matrix rank
at any repeated center, with the usual scalar power sums.
We will lift the generators to Taylor data and compare their
spherical relations at distinct centers. The obstruction leaves
other domains and the exceptional couplings open.

Let $\mathfrak d$ be the Lie algebra of Laurent differential
operators in one variable with the commutator bracket.
Write $E=Y\partial_Y$ and $J(D)$ for the symbol of a Lie
element in $U(\mathfrak d)$. In particular $J(1)=p_0$ is
primitive and is different from the unit. Use the Poincar\'e-
Birkhoff-Witt symmetrization. A term of length $r$ is a
symmetric sum of tensors
\[
             f(Y_1,\ldots,Y_r)\,
             E_1^{l_1}\otimes\cdots\otimes E_r^{l_r}.
\]
The notation for $f$ is extended linearly from separated
coefficients. Replace the Laurent polynomials in these
coefficients by
\begin{equation}\label{rep:cm-jets}
        \prod_{x\in(\mathbb C^\times)^r}
                     \mathbb C[[t_1,\ldots,t_r]],
                 \qquad Y_i=x_i e^{t_i}.
\end{equation}
Use the product of the finite Taylor tests, with bounded
length and bounded differential orders at each elliptic
order. Impose simultaneous symmetry of slots, centers and
orders. Use the same completion across tensor legs. Denote
the resulting filtered space by $\mathcal J$.

\begin{lemma}\label{rep:cm-jet-hopf}
The enveloping algebra operations extend to a filtered
cocommutative Hopf algebra on $\mathcal J$ with completed
filtered tensor products. Use the directed union of complete
bounded pieces, with continuity on each pair of pieces.
Its coproduct
distributes the slots over the two factors, including all
choices, retaining the coefficient in the joint variables.
Its antipode on a symmetrized term of length $r$ is $(-1)^r$.
It acts in rank $N$ on Taylor germs at every ordered tuple by
extending $J(D)\mapsto\sum_i D_i$.
\end{lemma}
\begin{proof}
For multiplication in the symmetrized basis reorder finite
words by interchanges and brackets. A bracket differentiates
the two coefficients finitely many times and then identifies
their variables. In~\eqref{rep:cm-jets} identifying two slots
uses the entry with the same center and substitutes the same
formal variable after differentiation. For bounded lengths
and orders, every finite output test therefore uses finitely
many input tests. The same holds for the unshuffle coproduct,
the projection to length zero, the indicated sign map, and
the rank action, in which several slots can act on the same
particle. On a fixed length and order piece Laurent polynomials
are dense by interpolation of finitely many Taylor coefficients
at distinct tuples, followed by symmetrization. All identities,
including both antipode contractions, now follow by continuity
from the enveloping algebra. The bounds are essential. We do
not compose unrestricted series of differential operators.
\end{proof}

Take the tensor product of this Hopf algebra with the dynamical
algebroid with translations, over the constants, with the
indicated completions. The moment maps come from the dynamical
factor, and the counit on the particle factor is scalar.
The two antipodes and coproducts act factorwise.
One can identify particle rank with the signed color degree
by imposing $J(1)=\sum_a a e_a$. Their difference is central
and primitive, with counit zero and antipode its negative.
It thus generates a Hopf ideal, taking closures on the
bounded pieces. The positive particle realizations below obey
this relation. Since the particle coproduct is cocommutative,
its contribution to the checked exchange is the ordinary flip
of particle factors.
Indeed in a mixed tensor the two dynamical legs commute with
all particle operators. This proves the universal identities
for the product, first on finite particle words and then on
the completed Taylor tests.

\subsubsection{The Hamiltonians and their chamber expansions}
Define the symmetric kernel
\begin{equation}\label{rep:cm-jet-V}
 V(x)=g(g-h)\left\{\frac{x}{(1-x)^2}+
        \sum_{m>0}\frac{m\omega^m}{1-\omega^m}
                                   (x^m+x^{-m})\right\}.
\end{equation}
Let $\widetilde V_0$ be the coefficient of length two and
differential orders zero obtained by taking the Taylor series
of $V(Y_2/Y_1)|_{\omega=0}$ for distinct centers and the zero
series for equal centers. Only the singular term needs this
choice. The elliptic correction is regular on the diagonal,
coefficient by coefficient. Write $J_2$ for symmetrization of
two slots, with
$J_2(f\otimes g)=(J(f)J(g)+J(g)J(f))/2$.

\begin{theorem}\label{rep:cm-jet-eval}
In every positive rank with distinct centers the following
elements give the indicated stable generators in the ordinary
differential convention,
\begin{equation}\label{rep:cm-jet-lifts}
 \begin{aligned}
 \widetilde p_m&=J(Y^m),\qquad \widetilde{\mathsf I}_1=hJ(E),\\
 \widetilde{\mathsf H}(0)&=-\tfrac{h^2}{2}J(E^2)
                             +\tfrac12 J_2(\widetilde V_0),\\
 \widetilde{\mathsf H}(\omega)&=\widetilde{\mathsf H}(0)
     +g(g-h)\sum_{m>0}\frac{m\omega^m}{1-\omega^m}
               (\widetilde p_m\widetilde p_{-m}-p_0).
 \end{aligned}
\end{equation}
On disjoint blocks their coproduct gives the rational
coefficients of Theorem~\ref{rep:cm-stable-cop} before expansion.
The checked universal tensor of Proposition~\ref{rep:cm-offset}
with the particle flip, in the expansion frames described
below and on distinct colors, gives the checked operator of
Proposition~\ref{rep:cm-Bloch-R}. In particular its unflipped
form intertwines the expanded particle coproduct with its
opposite on those images.
\end{theorem}
\begin{proof}
The singular interaction acts by
$\tfrac12\sum_{i,j}\widetilde V_0(Y_i,Y_j)$. Its diagonal terms
are zero and each unordered pair occurs once. In the regular
correction subtracting $p_0$ removes the equal indices even at
a repeated center. Splitting the two slots and using primitivity
of the power sums gives
\[
 \Delta\widetilde{\mathsf H}=
 \widetilde{\mathsf H}\otimes1+1\otimes\widetilde{\mathsf H}
                         +\widetilde V_{1|2},
\]
where the last term consists of the mixed singular kernel
and the two mixed power sums at each positive mode, with
one multiplication slot on each side.
It acts by $\sum_{i\in A,j\in B}V(Y_j/Y_i)$ for disjoint
supports. Expanding the first term in braces
in~\eqref{rep:cm-jet-V} gives exactly~\eqref{rep:cm-stable-H},
including the coefficient $1/(1-\omega^m)$. The other
generators are primitive. Since the rank actions are algebra
maps, this comparison holds on every word in the generators.

For completeness all the ordinary integrals of oval~6 can
also be lifted directly, independently of a choice of words.
In length $r$ take the kernel
\[
 \frac{1}{r!}\sum_M
     \prod_{\{i,j\}\in M} V(Y_j/Y_i)
     \prod_{i\notin V(M)} hE_i ,
\]
with matchings of all $r$ slots as in~\eqref{rep:46-matching}.
Take its Taylor coefficients at distinct centers and prescribe
zero on tuples with a repeated center. Symmetrize as above.
The surviving assignments in the rank action are precisely
injections. Each $r$-subset occurs $r!$ times, and the
unpaired derivatives act in variables absent from the
paired coefficients. This proves the formula on the disjoint
locus. It makes no assertion of equality of different lifts
on the diagonals.

For the dual family at oval~4 the section
\[
 \widetilde F(z)=\exp\left[-\sum_{m>0}
    \frac{z^m\widetilde p_m+\omega^m z^{-m}\widetilde p_{-m}}
              {m(1-\omega^m)}\right]
\]
is group-like by primitivity. Consequently the normalized
section on two blocks is
\[
 \frac{\widetilde F_A(z)\widetilde F_B(z)}
      {[z^0](\widetilde F_A(z)\widetilde F_B(z))},
\]
where $[z^0]$
denotes the constant Laurent coefficient. This recovers
\eqref{rep:cm-modes} in the spectral realization, with the
opposite multiplication of Corollary~\ref{rep:46-stable}.
The comparison concerns the normalized particle families.
Individual ordered reflection factors still use the mode
pullbacks of Section~\ref{rep:cm-universal}.

Here is the precise identification of the state spaces.
Use the completed tensor product of the single-particle Taylor
modules at distinct centers $x_j$. Label the original strands
$1,\ldots,N$ and attach $X_j$ to strand $j$, retaining that
name through ordinary flips. Keep $u_j$ as external constants
independent of the dynamical variable throughout tensoring.
In the rational frame take the word basis on the distinct-color
orbit and one common coefficient
\[
 X^u f(X),\qquad
 f\in\mathbb C[X_1^{\pm1},\ldots,X_N^{\pm1},
                  (X_i-X_j)^{-1}_{i<j}][[\omega]].
\]
Embed it by $e^{\sum_j u_j t_j} f(x_1 e^{t_1},\ldots,x_N e^{t_N})$
up to a constant choice of branch. This is injective on rational
coefficients and $X_j\partial_{X_j}=\partial_{t_j}$.
Match the original strand names bijectively with the colors.
For the word $a$ use $X_j=Y_{a^{-1}(j)}$ to identify this
coefficient with the summand of~\eqref{rep:cm-Bloch-space}.
This is a joint change of basis on the color orbit. Set the
incoming height to $u$ only after forming the full crossing. A diagonal color entry keeps this substitution.
An exchanged entry interchanges the two $Y$'s. The particle
flip leaves the coefficient unchanged in the persistent names.
Thus the raw checked crossing in these frames is $\mathcal B_i$.
The rational action is symmetric in the particle names.
Restriction to the kernels at spacing $k$ gives the required
block sectors by Theorem~\ref{rep:cm-exchange}.

Keep copies for all lists of integer offsets, even if they
do not specify a chamber. For each block partition read the
current strand order from consecutive offsets, perform the
word-dependent substitution, then apply $\iota_\pi$ in the
current $Y$ slots. The order in the persistent $X$ variables
is the pullback of this chamber by the substitution. Between such copies
the raw shift and checked crossing become
$\iota_{\pi'}\mathcal B_{A,B}\iota_\pi^{-1}$.
For the other copies keep the rational frame. Equivalently one
can retain the full Taylor modules everywhere and use expansion
frames only on the subspaces with rational coefficients.
Generic Taylor data need not have Laurent expansions at the
boundary. Compositions cancel intermediate frame changes.
Restoring the original names of the slots gives
\eqref{rep:cm-Bloch-exchange}. This last comparison uses only
the specified crossings and particle words. It does not
specialize every natural family at a fixed dynamical parameter.
\end{proof}

\paragraph{Why keep the Taylor data at equal centers?}
There is a precise obstruction to discarding them after the
construction. Let $L$ be the length-two coefficient equal to
one on pairs of equal centers and zero elsewhere, with all
higher Taylor coefficients zero. Then
\[
        B=J_2(L)-p_0,\qquad
        S(B)=J_2(L)+p_0 .
\]
On every distinct tuple $B$ acts by zero, whereas $S(B)$
acts by $2N$. The common kernel of the distinct-point
evaluations is therefore not an antipode-stable ideal.
The formulas above give lifts of the particle actions.
They do not define an identification of the enlarged Hopf
algebroid with the stable spherical algebra. Section~\ref{rep:cm-strata} identifies the collision data
forced by the two-particle interaction. The change of expansion
still requires a common domain of continuation.

%% file: sections/rep-46-collisions.tex
\subsection{Collision strata and the smallest particle algebra}
\label{rep:cm-strata}
Can one recover the collision data from the two Hamiltonian
families? We first answer this question for the coefficients of
the particle operators. A partition records which centers coincide.
Within each block the particles can still move independently to
infinitesimal order. We will show that the power sums, the quadratic
Hamiltonian and the Hopf operations generate a smaller algebra
if we retain joint coefficients across a split. We then exhibit
a spherical relation which fails at a collision for \emph{every}
regular differential realization on the full ordered germs
with the usual power sums, at generic coupling.

\subsubsection{Two particles}
Write $X=\mathbb G_m$, $x=Y_1$, $y=Y_2$, and divide the singular
pair interaction by $g(g-h)$. The two coefficient rings together
give
\begin{equation}\label{rep:cm-two-rings}
 \mathbb C[x^{\pm1},y^{\pm1},(x-y)^{-1}]
       \times \mathbb C[x^{\pm1},y^{\pm1}],
 \qquad
 W=\left(\frac{xy}{(x-y)^2},0\right).
\end{equation}
The second factor is read by Taylor expansion at $(c,c)$.
For example $x-y$ vanishes at this point but has a nonzero
first normal derivative. Identifying $x$ and $y$ in that factor
would lose this derivative.

There is a differential characterization of the zero in
\eqref{rep:cm-two-rings}. Put $z=y/x$. Continue the equation
of the singular part,
\[
 \big((1-z)z\partial_z-(1+z)\big)W=0,
\]
to the formal neighborhood of the diagonal. On the lowest
nonzero term of degree $n$ in $z-1$ the leading multiplier
is $-(n+2)$. Hence the only regular solution there is zero.
The positive powers of $\omega$ in~\eqref{rep:cm-jet-V} are
Laurent polynomials and retain their ordinary restrictions.
This characterizes the lift of Theorem~\ref{rep:cm-jet-eval}
with the indicated splitting of the potential.

Both components of~\eqref{rep:cm-two-rings} can be recovered
from $W$ and the coordinates. Indeed
\[
 b_{12}=\frac{(x-y)W}{xy}=\big((x-y)^{-1},0\big),
 \qquad 1-(x-y)b_{12}=(0,1).
\]
Thus the interaction itself detects the collision component.

\subsubsection{The geometry in arbitrary rank}
For a finite set $I$ and a partition $\pi$ of $I$ define
\begin{align*}
 U_\pi&=\{Y\in X^I:Y_i\ne Y_j\text{ if }i\not\sim_\pi j\},\\
 S_\pi&=\{Y\in U_\pi:Y_i=Y_j\text{ if }i\sim_\pi j\}.
\end{align*}
Here $S_\pi$ is the configuration space of distinct points
indexed by the blocks. Consider the two spaces
\begin{equation}\label{rep:cm-stratum-spaces}
 \coprod_\pi U_\pi,\qquad
 \coprod_\pi \widehat{U_\pi}_{S_\pi}.
\end{equation}
The first parametrizes a tuple together with a locally constant
partition such that the graphs of points in different blocks are
disjoint. The second requires equality within a block on the
reduction of a nilpotent test scheme. It retains the entire formal
neighborhood in the ambient product. We use completion along
a closed subscheme as in \cite[Tag 0GXT]{RepCMStacks}.

Write $A_I$ and $\widehat A_I$ for their rings of functions.
On $\mathbb G_m$ these are
\begin{equation}\label{rep:cm-stratum-rings}
 \begin{aligned}
 A_I&=\prod_\pi A_\pi,\qquad
 A_\pi=\mathbb C[Y_i^{\pm1}:i\in I]
           [(Y_i-Y_j)^{-1}:i\not\sim_\pi j],\\
 \widehat A_I&=\prod_\pi\varprojlim_n A_\pi/
     (Y_i-Y_j:i\sim_\pi j)^n .
 \end{aligned}
\end{equation}
Taylor expansion at the points of $S_\pi$ embeds each system
in~\eqref{rep:cm-jets}. For the completed ring, choose one
representative per block. The successive normal coefficients
are regular functions on $S_\pi$ and are detected by their values
there. The choice of representatives is unnecessary in the
definition. The inclusions are strict already for two slots.
For instance a formal exponential of $x-y$ on the second
component need not be a Laurent polynomial. The pointwise
product in~\eqref{rep:cm-jets} even allows a function supported
at one prescribed center.

A map $\alpha:I\to J$ induces substitution $Y_i\mapsto Y_{\alpha(i)}$.
On the component $\tau$ of the target ring take the input
component $\alpha^*\tau$. Every inverted difference remains
invertible, and the ideal of the input stratum maps into the
ideal of the output stratum. The Euler derivatives preserve
$A_I$ and lower normal order by at most one. In particular,
taking brackets and then identifying variables is well defined.
These assertions also follow directly from the two spaces
in~\eqref{rep:cm-stratum-spaces}.

\begin{proposition}\label{rep:cm-strata-min}
The smallest unital system of coefficient rings containing the
Laurent coordinates and $W$ of~\eqref{rep:cm-two-rings}, closed under
substitution of slots, is $A_I$. With closure in the normal
adic topology it is $\widehat A_I$. For the latter assertion
one may start with any regular formal value on the collision
component of the pair.
\end{proposition}
\begin{proof}
For each pair multiply $b_{ij}$ by $Y_i-Y_j$ to get the
indicator of different blocks. Products of these indicators
and their complements give every partition idempotent.
On the corresponding summand the $b_{ij}$ supply all
inverted differences in~\eqref{rep:cm-stratum-rings}.
This generates $A_I$, whose normal completion is $\widehat A_I$.
For an arbitrary regular lift $W'$ the sequence
$((x-y)^2 W'/(xy))^n$ is identically one on the distinct
component and tends to zero on the other. Multiplying $W'$
by the limit recovers $W$.
\end{proof}

The spaces~\eqref{rep:cm-stratum-spaces} and all substitutions
make sense on the elliptic curve itself. There one uses the
structure sheaves and the invariant vector field. In particular,
the elliptic pair potential on the complement of the diagonal
and zero on the other component give a global section of the
split space. Locally this section also generates the algebraic
coefficient sheaves together with regular functions, invariant
derivatives and substitutions. Indeed, for a local equation $d$
of the diagonal the product of $d^2$ with the meromorphic
potential is a unit near it. Thus on the split space we recover
the distinct-block projector and the partial inverse of $d$.
Away from the diagonal some invariant derivative of the
potential, possibly of order zero, is a unit at the given point.
This again gives the projector. The partition argument now
applies to the localizations along all the pair divisors.

This prescription sets the \emph{whole} interaction
to zero on that component. In the multiplicative chart it
differs from~\eqref{rep:cm-jet-lifts} by the regular elliptic
correction on equal centers. The two prescriptions agree on
distinct particles. The Laurent power sums still require the
cover. Neither construction extends the pole through the
diagonal of the original product.

\subsubsection{The tensor product and its minimality}
To split a list of particles we need the partition of the
\emph{union} of the two lists. For instance $A_{\{1,2\}}$
contains the mixed pole in~\eqref{rep:cm-two-rings}, whereas
$A_{\{1\}}\otimes A_{\{2\}}$ consists of Laurent polynomials.
Even the completion along the two separate singleton strata
adds nothing to this tensor product.

Here is a precise category in which to use joint coefficients.
For each list of tensor factors take the space in
Lemma~\ref{rep:cm-jet-hopf} with coefficients in $A_I$ for
the union $I$ of its PBW slots. Symmetrize within each factor
and retain the bounds on length and differential order.
Write $\mathcal J_A^{[n]}$ for this space on $n$ factors,
including the ground field for $n=0$. Use the same rule for
$\widehat A$. The tensor of lists is concatenation.
As maps take filtered continuous maps of the ambient Taylor
spaces whose tensor products with identities on any additional
factors preserve these subspaces. Here the maps must extend
to the joint Taylor spaces, with finite output tests determined
by finite input tests on each bounded piece. Use the restrictions
of these maps. They compose, and they tensor by acting successively
on disjoint lists. These extensions are unambiguous since
separated Laurent coefficients are dense for the ambient
Taylor tests. The interchange law follows on those coefficients.
Permutations of the factors give the symmetry.

\begin{theorem}\label{rep:cm-min-hopf}
The particle operations of Lemma~\ref{rep:cm-jet-hopf} define a
cocommutative Hopf object with the above tensor product, for
both $A$ and $\widehat A$. With either choice the product with
the marked dynamical algebroid and its chamber translations
has the same universal exchange as in
Proposition~\ref{rep:cm-offset} and Theorem~\ref{rep:cm-jet-eval}.

Suppose $h\ne0$ and $g(g-h)\ne0$. At elliptic order zero,
in the ordinary particle convention $\mathcal J_A^{[n]}$ is the smallest family of joint
spaces containing the unit, $\widetilde p_{\pm1}$ and
$\widetilde{\mathsf H}(0)$ of~\eqref{rep:cm-jet-lifts}, closed
under exterior products, permutations, multiplication, coproduct,
counit and antipode in arbitrary legs. Its normal adic closure
on bounded pieces gives the second family. For formal elliptic
series take the $\omega$-adic completion as well.
\end{theorem}
\begin{proof}
In PBW multiplication only derivatives, products and substitutions
of slots occur. The coproduct redistributes the same slots and the
antipode acts by the length sign. The observations following
\eqref{rep:cm-stratum-rings} therefore prove preservation with
any additional factors. All identities restrict from the
ambient Taylor spaces. For the product with the dynamical
algebroid take the balanced color tensors as before, using
joint coefficients only for the particle factors. The particle
flip preserves each system and intertwines the cocommutative
particle coproduct. This proves the two exchange identities
and the intertwining assertion by the same factorwise operations.
The particle lifts of Theorem~\ref{rep:cm-jet-eval} have
coefficients in $A$ at each elliptic order.

We prove generation over $\mathbb C(h,g)$. Write $H$ for
$\widetilde{\mathsf H}(0)$. Since the two-slot term is even,
\[
                S(H)-H=h^2 J(E^2).
\]
Inside the primitive Lie algebra the identities
\begin{align*}
 [E^2,Y^m E^l]&=Y^m(2m E^{l+1}+m^2 E^l),\\
 [Y^{\pm1}E,Y^n]&=nY^{n\pm1},\\
 [YE^{l+1},Y^{-1}]&=(E-1)^{l+1}-E^{l+1}
\end{align*}
give every Laurent differential operator. This includes the
primitive $J(1)$. Subtracting $H\otimes1+1\otimes H$ from
$\Delta H$ and dividing by $g(g-h)$ gives $W$ in two
separate primitive slots.

We explain how to multiply coefficients without assuming any
extra operation on the generated spaces. First take commutators
with $f_1(x)E_x$ and $f_2(y)E_y$ in the two legs. They supply all
Laurent multiples of $D^2W$ and, with one further Euler
derivative taken first, of $D^3W$, where $D=z\partial_z$.
On the distinct component these are
\[
 \frac{z(1+4z+z^2)}{(1-z)^4},\qquad
 \frac{z(1+z)(1+10z+z^2)}{(1-z)^5}.
\]
Both vanish on the collision component. After clearing powers
of $1-z$ the numerators are relatively prime in the Laurent
ring. B\'ezout's identity gives all Laurent multiples of the
distinct-component projector and of $b_{12}$.

Next one can put arbitrary differential orders in primitive
slots whenever all Laurent multiples of a coefficient are
available. Indeed in one slot
\[
 [P(E)Y^{-1},Yf]-[P(E),f]=f\big(P(E)-P(E-1)\big).
\]
Choose a polynomial $P$ with backward difference $E^l$.
This works successively in each slot, with all other orders
held fixed.

Finally join two kernels along any common slots, using the
commutator in each common slot. For one shared variable the rule is
\begin{equation}\label{rep:cm-join}
           [Y^{-1}fE,Yg]-[fE,g]=fg .
\end{equation}
The brackets are differences of the two orders of multiplication
after taking the exterior product. For several common slots
apply the two choices in~\eqref{rep:cm-join} independently
and expand. The identity holds first on separated coefficients
and hence on joint Taylor tests. Thus we may form any product
of the pair coefficients while retaining independent Laurent
multiples on the union of the slots.
Iterating allows every power of a partial reciprocal.
Proposition~\ref{rep:cm-strata-min} now gives all of $A_I$.
Putting in the differential orders and averaging the products
of the primitive slots within each prescribed leg recovers
every symmetrized PBW term. This proves minimality.
\end{proof}

\paragraph{Independence of the regular pair value.}
The same minimality holds for a symmetric change of the
collision component within the indicated coefficient rings.
For a pair lift $W'$ one subtracts
$g(g-h)J(W'(Y,Y))/2$ from the quadratic lift if needed to
remove self-interactions. This primitive term drops out of
the reduced coproduct. To see why the generation
argument still applies, observe that commutators of $S(H)-H$ with the two power sums
first give $J(Y^{\pm1}E)$ and hence all Laurent powers.
In the algebraic case $W'(Y,Y)$ is Laurent, as it is also
after restriction from the formal completion. We can therefore
remove the primitive correction.

The same two derivatives and B\'ezout identity now give all
Laurent multiples of a lift $b'$ of $(x-y)^{-1}$. Its collision
component is regular. The joins of~\eqref{rep:cm-join} give all
powers of $(x-y)b'$. Their limit in the normal adic topology
is the distinct-block projector. In the algebraic case, subtract
the Laurent collision value of $b'$ on both components before
multiplying by $x-y$. This gives a nonzero Laurent polynomial
on the distinct component and zero on the other. A polynomial
in the two Euler derivatives isolates a single monomial, by
interpolation on its finite exponent set. Multiplying by the
inverse monomial gives the same projector. In both cases this
recovers $b_{12}$ and the original system. Here the ambient
tensor operations are taken before identifying the rank
with the signed color degree.

\subsubsection{Closed subalgebras and Hopf quotients}
The tensor prescription is essential. In the original topology
on~\eqref{rep:cm-jets} the Laurent differential words already
form a dense subalgebra on bounded pieces. The primitive
commutators in the preceding proof show that no proper closed
antipode-stable particle subalgebra can contain the indicated
generators. There is a separate obstruction to quotienting.
Compare the criterion of Banica and Bichon for inner faithfulness
\cite[Proposition~2.8]{RepCMBanica}.

\begin{proposition}\label{rep:cm-inner}
The one-particle Taylor actions and their tensor products,
allowing repeated centers, separate the particle algebra in
Lemma~\ref{rep:cm-jet-hopf} and both systems in
Theorem~\ref{rep:cm-min-hopf}. Any Hopf quotient of the particle
factor through which all these tests factor has zero kernel.
\end{proposition}
\begin{proof}
For an element $a$ of length at most $r>0$ take
\[
 \left(\bigotimes_{i=1}^r(\rho_{x_i}-\varepsilon\,\mathrm{id})\right)
                       \Delta^{(r-1)}a ,
\]
where $\rho_{x_i}$ acts on germs at $x_i$. Subtraction kills
each assignment missing a leg. What remains is $r!$ times
the length-$r$ symmetric kernel acting on independent variables.
Its differential coefficients are recovered by applying it to
$\exp(\sum_i z_i t_i)$ and dividing by that exponential.
Allowing the centers to coincide detects every stratum.
Descending in length and using the counit at length zero proves
the assertion, coefficientwise for formal series.
\end{proof}

\subsubsection{A spherical relation at a collision}
The price of the regular Taylor action is visible already with
two particles. Work in the ordinary differential convention of
Corollary~\ref{rep:46-stable}. Write $H=\mathsf H(0)$ in the
stable algebra and set
\[
 L_m=-\frac{[H,p_m]}{m h^2}-\frac m2 p_m
         =\sum_i Y_i^m E_i \quad(m>0),\qquad
 L_0=\mathsf I_1/h .
\]
The equality on the right describes the rank actions.
In this convention
\begin{equation}\label{rep:cm-short-relation}
 [L_1,[L_1,H]]+\tfrac12[L_2,H]
               =-\tfrac{g(g-h)}4(p_1^2-p_2).
\end{equation}
Indeed the kinetic terms cancel. On $W=xy/(x-y)^2$ one has
$L_1W=-(x+y)W$, $L_1^2 W=2xyW$ and $L_2W=-(x+y)^2 W$.
Summing over pairs and using joint faithfulness proves the
relation. If one keeps the kinetic part and replaces the
two-body potential by a regular function, $[L_0,H]=0$
forces its restriction to $x=y$ to be constant. Both vector
fields are tangent there, so the left side vanishes on the
diagonal. The right side is $-g(g-h)x^2/2$.

In fact this relation detects exactly a weighted form of
the antipode obstruction at the end of
Section~\ref{rep:cm-hopf}. In the lifts of
\eqref{rep:cm-jet-lifts} put $\widetilde L_m=J(Y^m E)$.
For the indicator $L$ of equal centers the left side of
\eqref{rep:cm-short-relation} minus its right side becomes
\[
 \frac{g(g-h)}4\big(J_2(LY_1Y_2)-\widetilde p_2\big).
\]
Indeed the commutators differentiate the two slots of $W$
and vanish on its zero component, while
$\widetilde p_1^2=J_2(Y_1Y_2)$. On disjoint supports this
defect vanishes but its antipode acts by $g(g-h)p_2/2$.

\begin{theorem}\label{rep:cm-collision-obstruction}
Let $h\ne0$ and $g(g-h)\ne0$. At any ordered tuple with a
repeated center there is no unital realization of these stable
spherical operators by finite-order differential operators with
regular matrix coefficients on the full ordered formal germs
of positive finite matrix rank, with $p_m$ acting by the usual
scalar power sums. The obstruction applies already to the
constant elliptic coefficient.
\end{theorem}
\begin{proof}
First derive a family of identities on distinct particles.
Choose a polynomial $P$ with $P(0)=0$ and write
\[
 K(x,y)=(x-y)^4P(x)P(y)=\sum_{m,n>0} c_{mn} x^m y^n .
\]
In the stable algebra one has
\begin{equation}\label{rep:cm-collision-test}
\begin{aligned}
 &\sum_{m,n}c_{mn}[L_m,[L_n,H]]\\
 &\quad=-g(g-h)\sum_{i\ne j}P(Y_i)P(Y_j)
            Y_iY_j(Y_i^2+4Y_iY_j+Y_j^2).
\end{aligned}
\end{equation}
On the right each sum of $Y_i^aY_j^b$ over $i\ne j$ means
$p_a p_b-p_{a+b}$. In the kinetic part the coefficient of
$Y_i^{m+n}$ is a polynomial in $m,n$ of degree at most three
with differential operator coefficients. This follows by
commuting $E_i$ past the two powers. Its contraction with
$c_{mn}$ vanishes since the derivatives of $K$ through order
three vanish on the diagonal. For a multiplier $F$ the
first-derivative term involves $nY_i^{m+n}$ and vanishes
as well. The remaining sum is
$\sum_{i,j}K(Y_i,Y_j)E_i E_j F$. Now use
\[
 (x-y)^4 E_x E_y\frac{xy}{(x-y)^2}
                       =-xy(x^2+4xy+y^2)
\]
and joint faithfulness.

Suppose such a realization exists. The usual relation
$[[H,p_m],p_n]=-h^2 mn p_{m+n}$ fixes the quadratic symbol.
Indeed over the fraction field the differentials of
$p_1,\ldots,p_N$ form a basis by the Vandermonde determinant.
If the order exceeded two, all second momentum derivatives
of the leading symbol would vanish, a contradiction. In order
two the same test fixes the symbol to be the scalar kinetic
symbol. Hence $H=-h^2\sum_i E_i^2/2$ up to order one, and
\[
 L_m=\sum_i Y_i^m(E_i+B_i)
\]
with regular matrix coefficients $B_i$ independent of $m$.
The term $-mp_m/2$ in the definition cancels the derivative
of $Y_i^m$ from the quadratic part.

Choose a repeated center $c$ of multiplicity $s$ and set
\[
 P(x)=x\prod_{d\ne c}(x-d)^4 ,
\]
with one factor for each other distinct center $d$.
In the four products of the double commutator, put all
derivatives on the right. Each coefficient is a sum of terms
$Y_i^mY_j^n m^a n^b$ times regular matrices independent of
$m,n$, where $a+b\le3$. Indeed $H$ can differentiate the powers
at most twice and just one of the two vector fields can
differentiate the power of the other. After contraction with
$c_{mn}$ only derivatives of $K$ through order three occur.
All vanish at every ordered pair of centers. At $(c,c)$ use
$(x-y)^4$, and at the other pairs use the choice of $P$.
The right side of~\eqref{rep:cm-collision-test} there is
\[
                  -6g(g-h)s(s-1)c^4P(c)^2\,\mathrm{id},
\]
which is nonzero.
\end{proof}

The theorem concerns independent ordered variables. A reflection
operator, a pole canceled on a restricted space of sections, or
a differential operator in coordinates on the symmetric power
falls outside its hypotheses. In particular there is no conflict
with the Cherednik sheaf of Section~\ref{rep:46-global}.

\subsubsection{The cubic integral at a repeated pair}
One can ask just for commuting differential operators on these
germs, without imposing the other spherical relations. Already
the cubic symbol gives a restriction. The three-particle
term below is the determinant in the functional equation of
Braden and Byatt-Smith \cite{RepCMBBS}, up to sign and the
choice of differences. We allow a formal germ at just one
pair and an arbitrary lower-order correction to the operator.

\begin{proposition}\label{rep:cm-cubic-collision}
Let $N\ge3$, $h g(g-h)\ne0$, and suppose exactly two centers
coincide, say $x_1=x_2$. Write $Y_i=x_i e^{t_i}$,
$D_i=h\partial_{t_i}$ and
\[
 H=-\tfrac12\sum_iD_i^2+\sum_{i<j} V_{ij},\qquad
 V_{12}=f(t_2-t_1),\qquad
 V_{ij}=g(g-h)\frac{Y_iY_j}{(Y_i-Y_j)^2}
                  \quad\big(\{i,j\}\ne\{1,2\}\big).
\]
For every regular formal $f$ there is no commuting scalar
differential operator on the full ordered germs with principal
symbol $\sum_{i<j<l}D_iD_jD_l$.
\end{proposition}
\begin{proof}
Take the skew part under formal transposition $D_i^*=-D_i$.
Since $H$ is symmetric this preserves commutativity and the
cubic symbol. Subtract the skew operator
\[
 I^\circ=\sum_{i<j<l}D_iD_jD_l+
             \sum_{i<j}V_{ij}\sum_{l\ne i,j}D_l .
\]
The residual skew operator has order at most one. In
$[H,I^\circ]$ the terms of positive order cancel by
$(\partial_{t_i}+\partial_{t_j})V_{ij}=0$.
In particular the terms with a single $D_l$ are proportional
to $(\partial_{t_i}+\partial_{t_j})^2 V_{ij}$.
The contribution of each triple is the multiplier
\[
  -h\sum_{\rm cyc} V_{ij}\partial_{t_l}(V_{il}+V_{jl}).
\]
Consequently the vector part of the correction
$\sum_i A_iD_i+\tfrac h2\sum_i\partial_{t_i}A_i$
satisfies $\partial_{t_i}A_j+\partial_{t_j}A_i=0$.
Differentiating and cycling shows that every second derivative
of $A_i$ vanishes. The correction is an affine Killing field
and its commutator with $H$ differentiates just the potential.

Set all $t_i$ except $t_3$ to zero. Put $z=Y_3/x_1$ and
$G(z)=g(g-h)z/(1-z)^2$. The triple $1,2,3$ contributes
\[
                 2h\big(G(z)-f(0)\big) zG'(z) .
\]
The coefficient of $(z-1)^{-5}$ is $-4h g^2(g-h)^2$,
independent of the germ $f$. Every other triple
involves at most one singular pair there. Its contribution and
that of the affine field have poles of order at most three.
After restriction all terms are meromorphic in $t_3$, even for
formal $f$, so equality of germs would imply equality at this
pole. This is impossible.
\end{proof}

The proposition also applies to the constant coefficient of a
formal elliptic family with this symbol. Thus the marked exchange
and the particle formulas survive on disjoint supports, while
regularizing one pair does not in general preserve the commuting
integrals. The local question for the ordered Cherednik sheaf
is how to retain its reflections when forming the tensor product.

%% file: sections/rep-daha-6.tex
\subsection{Position periods of the ordered interlacing kernel}
\label{sec:cm-ordered-periods}
The ordered integral of Theorem~\ref{rep:46-jet-integral}
compares the two polarizations on jets of finite order at
each coefficient of $\omega$. Here we continue the kernel
itself from its regular germ. The construction
of its initial values and the geometry of its ordering scheme are
given in Section~\ref{rep:46-transform-global}. The distinction
between the two summands of~\eqref{rep:46-ordered} is essential.
Only the group average has been changed by $W_N$. We therefore
have to continue a scalar elliptic wave and an ordered
trigonometric system together.

Use $u_i=c_i/h$, $k=g/h$, $b=k-1$, $Y_i=e^{x_i}$,
$Z_i=e^{2\pi i u_i}$, $K=e^{\pi i k}$, $L=2\pi i\tau$ and
$\omega=e^L$. Take $h,k>0$, $k$ generic as in
Theorem~\ref{rep:46-jet-integral}. Start with real
$x_1>\cdots>x_N$ and $x_1-x_N<-\operatorname{Re}L$.
Use the scalar wave
$\Psi^\omega=h^{k\binom N2}|\Delta(A)|^k F_{N,\omega}(A;hu)$
of~\eqref{rep:46-Wkernel} with $A=-x/h$.
Write $\mathsf M_i$ for continuation by $2\pi i$ in $x_i$
inside this chamber.

\subsubsection{Two particles and the first derivatives}
In the logarithmic frame of~\eqref{rep:46-germ-D}, divide the
operators there by $h$ and denote them by $\mathcal D_i$ in this
subsection. Put $t=x_1-x_2$, $d=u_1-u_2$, let $P$ exchange the
two auxiliary lines and let $S=P s_{12}^x$ act simultaneously on
lines and arguments. Thus
\[
 \mathcal D_1=\partial_{x_2}-kP/t+\frac{kS}{1-e^{-t}},\qquad
 \mathcal D_2=\partial_{x_1}+kP/t-\frac{kS}{1-e^{-t}} .
\]
Let $G$ solve the undressed equations $\mathcal D_iG=u_iG$
with initial matrix~\eqref{rep:46-initial}. Set
$e_x=(1+S)/2$, $H=e_xG=E_cG$ and
$\mathcal K_\omega=\widehat W_2 G$. Here $E_c$ averages the
label action $s_{12}^u+k(1-s_{12}^u)/d$. Then
\[
 \mathcal K_\omega=G-H+W_2H,\qquad
 H=\frac{e_x(\mathcal D_1-\mathcal D_2)(1-e_x)\mathcal K_\omega}
          {d-k}.
\]
Indeed $\mathcal D_1 S=S\mathcal D_2+k$ gives
$e_x(\mathcal D_1-\mathcal D_2)e_x=k e_x$. Thus the values and
first derivatives at the two reflected arguments recover $G$.

For scalar continuation we change the initial basis on the right
as in~\eqref{eq:cm-turn-normalization}.

On the scalar column
$\mathbf f^\omega=(\Psi^\omega,\mathsf M_2\Psi^\omega)^{\mathsf T}$
the two first periods and the two finite detours have matrices
\[
 M_1=\begin{pmatrix}Z_1+Z_2&-1\\Z_1Z_2&0\end{pmatrix},
 \quad M_2=\begin{pmatrix}0&1\\-Z_1Z_2&Z_1+Z_2\end{pmatrix},
 \quad B_\pm=\begin{pmatrix}K^{\mp1}&0\\
                   K^{-1}(Z_1+Z_2)&-K^{\pm1}\end{pmatrix}.
\]
With the paths below, the two second periods act respectively by
$Y_1^b B_+ C$ and $Y_2^b C B_-$. Here, with
$S_j f(u)=f(u-be_j)$,
\[
 C=K\sum_{j=1}^2\frac{\omega^{u_j}}{Z_j-Z_{3-j}}
          \binom{1}{Z_j}(K^{-2}Z_j,\,-1)S_j .
\]
In particular in $C B_-$ the shift acts on the entries of $B_-$
too. The complementary summand $G-H$ never undergoes this label
shift. We derive these formulas in every rank.

\subsubsection{The scalar period matrices}
Index the first-period continuations by the monomials $T^m$ with
$0\le m_i<i$ in the algebra
\[
 R_Z=\mathbb C[T_1,\ldots,T_N]/
           (e_j(T)-e_j(Z):1\le j\le N).
\]
They form a basis by choosing the last root of the monic polynomial
first and dividing successively by the chosen linear factors.
Write $f_p^\omega=p(\mathsf M_1,\ldots,\mathsf M_N)\Psi^\omega$
and let $\mathbf f^\omega$ be the column in this basis. Use the
same notation for $\omega=0$ on the cylinder.
In the row convention of~\eqref{rep:cm-braid} the rules are
\begin{align}
 M_i:\ p&\longmapsto T_i p,\nonumber\\
 B_i^\epsilon:\ p&\longmapsto K^{-\epsilon}p+
 (K^{-1}T_i-KT_{i+1})\frac{s_i p-p}{T_i-T_{i+1}}.
 \label{eq:cm-period-braid}
\end{align}
For $P_j(t)=\prod_{l\ne j}(t-Z_l)/(Z_j-Z_l)$ define
\begin{align}
 (C\mathbf f^\omega)_p(u)
 &=K^{N-1}\sum_j\omega^{u_j}
 f^\omega_{P_j(T_1)p(T_2,\ldots,T_N,Z_j)}(u-be_j),
 \label{eq:cm-period-C}\\
 (C^{-1}\mathbf f^\omega)_p(u)
 &=K^{1-N}\sum_j\omega^{-u_j-b}
 f^\omega_{P_j(T_N)p(Z_j,T_1,\ldots,T_{N-1})}(u+be_j).
 \nonumber
\end{align}
Use $\omega^v=e^{Lv}$. In each summand the coefficients of the
polynomial are evaluated at the initial tuple and the reduction
takes place in the algebra of the shifted tuple.

For the second periods first take $L<0$, give the particles small
strictly increasing imaginary offsets and move one particle along
$L$ on its own track. Undo the offsets and deform the paths with
$L$ for complex periods. The transition for $x_i\mapsto x_i+L$ is
\begin{equation}\label{eq:cm-period-V}
 V_i=Y_i^b R_i,\qquad
 R_i=B_i^+\cdots B_{N-1}^+\,C\, B_1^-\cdots B_{i-1}^- .
\end{equation}
For three particles the three words are $B_1^+B_2^+ C$,
$B_2^+ C B_1^-$ and $C B_1^-B_2^-$. They act on six rows with
three possible shifts per word.

To prove the formulas, expand the integral in the Gamma-normalized
branches as in Proposition~\ref{rep:46-scalar-wronskian} and apply
\eqref{rep:46-Wkernel}. The dressing uses integral shifts, so first
turns still multiply each branch by the corresponding $Z_j$.
For adjacent labels with characters $t,t'$ and difference $d$,
the swapped contribution is $a(-d)=(K^{-1}t-Kt')/(t-t')$
by~\eqref{rep:cm-ab}. The constant row has phase $K^{-\epsilon}$.
This proves~\eqref{eq:cm-period-braid} by the finite wall theorem.
For the cyclic move in~\eqref{rep:cm-cyclic} group by the last
label $u_j$ at the endpoint. Its preimage has first label $u_j-b$.
The product of sine ratios is $K^{N-1}P_j(K^{-2}Z_j)$.
On the shifted tuple $P_j(T_1)$ selects exactly those assignments.
The other slots rotate, giving~\eqref{eq:cm-period-C}. To check
the inverse write $P_j(t;Z)$ for the polynomial at the initial
tuple and let $Z'$ replace $Z_j$ by $K^{-2}Z_j$. On a split
fiber the reverse move has to select the same label. Its
coefficient is evaluated at $Z'$, so
\[
 P_j(Z'_j;Z)P_j(Z_j;Z')=1,\qquad
 \omega^{u_j}\omega^{-(u_j-b)-b}=1 .
\]
The opposite composition gives the same cancellations.
The chosen track passes slots
$i+1,\ldots,N$, crosses the cut, and passes slots $1,\ldots,i-1$
on the opposite detour. This gives~\eqref{eq:cm-period-V}.

These calculations start at generic labels in the common branch
domain of Theorems~\ref{rep:cm-wall-thm} and~\ref{rep:cm-rotation}.
The integral itself continues along the indicated paths. Indeed
move the original interval by an ambient isotopy of the elliptic
curve carrying the top points along the path, and lift the moving
arc to the cover. Use this one arc for every interlacing variable.
On compact families of such embedded arcs the ratios of new gaps
to old gaps, including their diagonal limits, are bounded above
and away from zero. The regular theta factors satisfy the same
bounds since the arc has no distinct points differing by a period.
With the branches fixed by continuation, the original positive
Dixon-Anderson density times $C\exp(C'\sum_j|u_j|)$ dominates
the pullback. To verify independence of a small deformation fixing
the endpoints and the top points, write $\eta$ for the arc and
$V=\dot\eta/\eta'$. The derivative of the pulled back density $I$
is $\sum_a\partial_{s_a}(I V(s_a))$ in the integration parameters.
Cut off each gap $q$ at $\varepsilon$. At an internal facet
$V(s_a)-V(s_c)=O(q)$ cancels the $O(1/\varepsilon)$ derivative
of the cutoff in the boundary strip. At a fixed facet $V$ vanishes
at the endpoint. The mass of these strips tends to zero by the
majorant. Small holomorphic variations of the top points using
fixed smooth bumps now give the continued germs. The argument
also works on the cylinder at zero.

In particular the continued scalar wave is entire in the lifted
labels. When labels coalesce in compatible lifts, take the
combined sum in~\eqref{eq:cm-period-C}. To see the cancellation
let $Q(t)=\prod_j(t-Z_j)$ and choose a local logarithm $r(t)$
with $e^{2\pi i r(t)}=t$ on the cluster. Replace the selected
lift by $r(t)-b$ after removing $r(t)$ from the unordered list,
and replace the numerator of $P_j(T_1)$ by
$(Q(T_1)-Q(t))/(T_1-t)$. On the distinguished-root space $Q(t)=0$
the resulting numerator is holomorphic by monic division and
symmetry. Its residue sum after division by $Q(t)$ supplies the
denominators $Q'(Z_j)$ at simple roots and the corresponding jets
at multiple roots. This prescription is independent of the
extension off the distinguished-root space. It does not invert
the evaluation matrix of a repeated tuple.

\subsubsection{Recovering the ordered component in every rank}
Use $P_w$ for left multiplication on the regular representation,
$x_w=(x_{w(1)},\ldots,x_{w(N)})$ and $a'=N+1-a$.
Use $\mathcal D_i$ as above in arbitrary rank, with
$S_i^x=P_{i',(i+1)'}s^x_{i',(i+1)'}$.
Let $G,H=e_x G=E_cG$ be as in the two-particle calculation and
$\mathcal K_\omega=\widehat W_N G$. Initially suppose
$u_i-u_j\notin\pm k+\mathbb Z$ for $i\ne j$.
The projection identities are
\begin{align}
 e_x\mathcal K_\omega&=W_NH,\qquad
 (1-e_x)\mathcal K_\omega=G-H,\nonumber\\
 e_x(\mathcal D_i-\mathcal D_{i+1})(1-e_x)\mathcal K_\omega
  &=(u_i-u_{i+1}-k)H,\qquad i<N.
 \label{eq:cm-ordered-recover}
\end{align}
Indeed $e_x(\mathcal D_i-\mathcal D_{i+1})e_x=k e_x$ follows by
sandwiching the mixed Hecke relation between the two averages.
Conversely,
\begin{equation}\label{eq:cm-ordered-reconstruct}
 G=N!\prod_{i<j}\frac{\mathcal D_i-u_j}{u_i-u_j+k}\,H .
\end{equation}
To see this, the identity coefficient of $E_c$ is
$\prod_{i<j}(1+k/(u_i-u_j))/N!$. Its translates give the other
coefficients by right invariance under the $S_i^c$. Their sum
is one by cancellation of residues and comparison at infinity.
Each nonidentity assignment sends some $i$ to $j>i$ and is
annihilated by $\mathcal D_i-u_j$. On the identity assignment the
remaining product cancels the coefficient of $E_c$. This also
proves~\eqref{eq:cm-ordered-reconstruct} at compatible repeated
labels by continuation.

Choose a local matrix $J$ with
\[
 dJ=J k\sum_{a<l}P_{al}\,d\log(x_a-x_l)
\]
normalized to the identity at a regular point $x_*$ in the real
chamber close to the full position collision. It exists by
Proposition~\ref{rep:46-regular-action}.
For each $w$ take a reduced positive braid in a small neighborhood
sending $x$ to $x_w$. Let $B_w$ be its product of
\eqref{eq:cm-period-braid} and let
$J^{\rm cont}(x_w)P_w^{-1}=M_w^{\rm loc}J(x)$.
The matrices $M_w^{\rm loc}$ are constant by covariance.
For the coordinate row $\ell$ of the identity permutation put
\[
 L_*=(\ell M_w^{\rm loc})_{w\in S_N},\qquad
 \mathcal R(f)=L_*^{-1}\big((B_w f)^{\mathsf T}\big)_{w\in S_N}.
\]
Each parenthesis on the right denotes a matrix formed by stacking
the indicated rows. At $k=0$ the rows of $L_*$ permute the
coordinate rows, proving invertibility at generic $k$.

We distinguish two normalizations. Write
$\mathcal K_\omega^{\rm init}=\mathcal K_\omega^{\rm reg}$
for the kernel of Theorem~\ref{rep:46-jet-integral} and write
$G^{\rm init},H^{\rm init}$ for the corresponding undressed
solution and its mean. We choose a new basis on the right,
indicated by the superscript $\mathrm{turn}$, such that
\begin{equation}\label{eq:cm-turn-frame}
 JH^{\rm turn}=\mathcal R(\mathbf f^0),\qquad
 J e_x\mathcal K_\omega^{\rm turn}=\mathcal R(\mathbf f^\omega).
\end{equation}
Indeed $JH^{\rm init}$ satisfies the scalar trigonometric system entrywise
by Proposition~\ref{rep:46-regular-action}. Reduction by the
elementary principal symbols and the nonzero Wronskian of
Proposition~\ref{rep:46-scalar-wronskian} give a matrix $B(u)$
with $\ell JH^{\rm init}=(\mathbf f^0)^{\mathsf T}B(u)$. Continue along
the chosen small braids. Since $P_w H^{\rm init}(x_w)=H^{\rm init}(x)$,
this gives $JH^{\rm init}=\mathcal R(\mathbf f^0) B(u)$.
A null column of $B$ would also be killed by $G^{\rm init}$
by~\eqref{eq:cm-ordered-reconstruct},
contradicting the invertible initial matrix.

Both $E_cG^{\rm init}$ and the scalar turns are symmetric in
the labels. Uniqueness of the expansion gives $B(s_i u)=B(u)$.
To prove its invariance under unit shifts apply the undressed
first Hamiltonian in $u$ to $\ell JH^{\rm init}$ and subtract the corresponding
equation for the turns. The difference is
\[
 \sum_i\prod_{j\ne i}\left(1+\frac{k}{u_i-u_j}\right)
 (\mathbf f^0(u+e_i))^{\mathsf T}\big(B(u+e_i)-B(u)\big)=0 .
\]
The shifted quadratic characters involve the distinct values
$\sum_j u_j^2+2u_i+1$. Separating them and using the Wronskian
once more proves periodicity, first generically and then on the
orbit chart. Thus right multiplication by $B^{-1}$ respects
the ordered equations and gives the first identity
in~\eqref{eq:cm-turn-frame}. The second follows by dressing,
since the finite $B_w$ are symmetric polynomial matrices in
the $Z_j$ and $W_N$ uses integral label shifts.

Let $v_{\rm triv}$ be the all-ones vector and $e_0$ the coordinate
vector of the constant monomial. The two normalizations satisfy
\begin{equation}\label{eq:cm-turn-normalization}
 \mathcal K_\omega^{\rm turn}=\mathcal K_\omega^{\rm init}B(u)^{-1},
 \qquad
 B(u)v_{\rm triv}=|\Delta(x_*)|^{-k}e_0 .
\end{equation}
Indeed $H^{\rm init}v_{\rm triv}=F_{N,0}(A;hu)v_{\rm triv}$ by
Theorem~\ref{rep:46-jet-integral}. On this line $J$ multiplies by
$|\Delta(x)/\Delta(x_*)|^k$, so
$(\mathbf f^0)^{\mathsf T}B(u)v_{\rm triv}
=\ell JH^{\rm init}v_{\rm triv}=|\Delta(x_*)|^{-k}\Psi^0$.
Independence of the turns proves the second identity.
We use the turn basis below. Right multiplication by $B(u)$
restores the initial basis.
The continued scalar solutions realize the formal dressing on this
kernel. The argument requires no convergence of the dressing
operator on arbitrary functions.

\begin{theorem}\label{thm:cm-ordered-periods}
On the preceding charts the position periods of the ordered kernel
are determined by its reflected germs, with first derivatives
as in~\eqref{eq:cm-ordered-recover}. The scalar input is
$\mathbf f^\omega=(\ell J e_x\mathcal K_\omega)^{\mathsf T}$.
Continue this column by $M_i$ or $V_i$, respectively. For the
undressed part form $U_w=J(x)P_wG(u,x_w)$ and solve
\begin{align}
 dU_w={}&\sum_a u_{a'}\,dx_{w(a)} U_w
 + k\sum_{a<l}
 \frac{d(x_{w(a)}-x_{w(l)})}{1-\exp(-(x_{w(a)}-x_{w(l)}))}
       U_{w s_{al}} .
 \label{eq:cm-period-connection}
\end{align}
At the end of the path the reflected germs are
\begin{equation}\label{eq:cm-period-end}
 P_w\mathcal K_\omega^{\rm out}(u,x_w^{\rm out})=
 J_{\rm out}^{-1}\left(U_w^{\rm out}-\frac1{N!}\sum_v U_v^{\rm out}
                         +\mathcal R(\mathbf f^{\omega,{\rm out}})\right).
\end{equation}
The continuation in~\eqref{eq:cm-period-connection} uses the original
labels even when $V_i$ translates the scalar column.
\end{theorem}
\begin{proof}
Recover $G$ from~\eqref{eq:cm-ordered-recover}. On differentiating
$U_w$ the logarithmic terms of $\mathcal D_i$ cancel against
$dJ$ by $P_wP_{al}P_w^{-1}=P_{w(a)w(l)}$. The two remaining
terms of each pair give the indicated difference of differentials
and the simultaneous reflection changes $w$ into $ws_{al}$.
This proves~\eqref{eq:cm-period-connection}. The mean of the
$U_w$ is $JH$, so the replacement of this mean by
$J e_x\mathcal K_\omega$ gives~\eqref{eq:cm-period-end}.
Use the permuted paths for the reflected arguments. Reversing them
inverts this transport on its image, with the prescribed label shifts.
\end{proof}

\subsubsection{Marked exchanges and the mode of a translation}
Choose a local frame $P_z(u)$ of the direct image in
Proposition~\ref{rep:46-ordering} on compatible lifts. Propagate it
by $P_{s_j z}(u)=\mathcal A_j(z;u)P_z(u)$ using~\eqref{rep:46-order-A}.
The braid and inverse relations give consistency at generic marks.
This ordering index is independent of the auxiliary index of $U_w$.
At each endpoint trivialize the common symmetric line of
Proposition~\ref{rep:46-sharp-degree} and choose independent columns.
By Proposition~\ref{rep:46-frame-divisor} these choices must be local.

\begin{proposition}\label{prop:cm-period-exchange}
On the marked column $P_z(u)\mathcal K_\omega^{\mathsf T}$
the block of a turn operator $R_\nu$ from $u-b\nu$ to $u$
is given in the marked frame by
\begin{align}
 \widehat R_{z,\nu}(u)&=P_z(u)R_\nu(u)P_z(u-b\nu)^{-1},\nonumber\\
 \mathcal A_j(z;u)\widehat R_{z,\nu}(u)
 &=\widehat R_{s_j z,\nu}(u)\mathcal A_j(z;u-b\nu).
 \label{eq:cm-marked-period}
\end{align}
At repeated labels use the combined holomorphic expression on
the ordering scheme. These identities pull back simultaneously
for every finite sequence of nonzero integral dilations.
\end{proposition}
\begin{proof}
The second equality follows by cancellation of the frame at each
endpoint. On overlaps a change $P_z\mapsto P_z D$ replaces the
coordinate matrix $R_\nu(u)$ by
$D(u)^{-1}R_\nu(u)D(u-b\nu)$. Thus the two factors in the first
formula transform at their own endpoints. The extraction of the
undressed component uses position
operators alone, and~\eqref{eq:cm-period-connection} has scalar
coefficients on the ordering index. The same two frame changes
therefore apply at every stage of~\eqref{eq:cm-period-end}.
At a collision use the divided difference of~\eqref{rep:46-order-A}
before restricting to the fiber and the combined scalar turns
of~\eqref{eq:cm-period-C}. In general the individual summands with
a Lagrange denominator have no separate limit.

For $m\ne0$ put $t_m(x,u)=(m r_m x,r_m u/m)$, where $r_m$ is
the reversal for negative $m$ and the identity otherwise. Relist
the auxiliary indices too. For $m>0$ the diagonal in
\eqref{eq:cm-period-connection} is unchanged, and its pair term
becomes $km\,d\delta/(1-e^{-m\delta})$ for
$\delta=x_{w(a)}-x_{w(l)}$. The residue is still $k$.
A step $L/m$ now shifts a selected unscaled label by $-mb$.
For a full period formed by repeating the lifted track $m$ times
the scalar transitions are
\[
 M_i(u/m)^m,\qquad
 \omega^{b\binom m2}e^{bm^2x_i}(R_i^m)_{u/m}.
\]
Indeed the $j$th prefactor is $\exp(b(mx_i+jL))$ for
$0\le j<m$, and every shift acts on subsequent coefficients.
Use the reversed paths and indices for a negative dilation.
With $\Lambda_x=2\pi i\mathbb Z+L\mathbb Z$, take
$X_M=\{x:M(x_a-x_l)\notin\Lambda_x,\ a\ne l\}$.
A finite list of words is defined on the level given by the
least common multiple of the absolute values of all partial
products. The pullback uses $X_{|m|M}\to X_M$ and is compatible
with refinement since $t_mt_n=t_{mn}$. This proves the assertion.
\end{proof}

For clarity, in the original slot names at scale $m$ let
$G_m(u,x)=G(u/m,mx)$ and let $\widehat W_{N,m}$ be the dressing in
$u/m$ pulled back to $u$. By~\eqref{rep:46-word} its matched mode
satisfies
\[
 A_i[m]G_m=e^{mx_{i'}}G_m,\qquad
 \widehat W_{N,m}A_i[m]\widehat W_{N,m}^{-1}\mathcal K_{\omega,m}
     =e^{mx_{i'}}\mathcal K_{\omega,m},
 \qquad \mathcal K_{\omega,m}=\widehat W_{N,m}G_m .
\]
Indeed the step in $u$ is $m$, and rescaling takes the word
to the undressed unit translation. The second equality is formal
in $\omega$. Conjugation depends on $m$. At each formal order a
theta current involves only finitely many such modes. There is
no common open regular configuration chart for all the pullbacks,
since the excluded differences contain all torsion points.

\subsubsection{Acting by currents on a fixed germ}
\begin{proposition}\label{prop:cm-period-sum}
In the normalization~\eqref{eq:cm-turn-frame}, for generic $k>0$
the continued ordered kernel on regular position germs is entire
in the lifted labels. For fixed $0<|\omega|<1$ every finite ordered
product of the currents~\eqref{rep:46-mode} on this kernel converges
absolutely, locally uniformly in the labels and nonzero current
variables. The assertion includes compatible label collisions.
\end{proposition}
\begin{proof}
By~\eqref{eq:cm-turn-frame} the average is obtained from the scalar
turns by finite matrices polynomial in the $Z_i$, followed by a
position matrix. The arc estimate above bounds the result by
$C\exp(A\sum_i|u_i|)$ on compact families of regular germs.
Cauchy estimates give the same bound for any fixed finite number
of position derivatives, after changing the constants.

By~\eqref{eq:cm-ordered-reconstruct} the only possible label poles
of the undressed $G$ in this normalization are $u_i-u_j=-k$ for
$i<j$. Put $r u=(u_2,\ldots,u_N,u_1+1)$. The cyclic identity in the
proof of Theorem~\ref{rep:46-jet-integral} gives
\[
 G(r^i u,x)=(\pi^x)^iG(u,x),\qquad
 \pi^x=S_{N-1}^x\cdots S_1^xY_N .
\]
The change of initial frame preserves this identity by symmetry
and unit periodicity of $B$. In the new order the difference of
the two labels is $u_j-u_i-1=k-1$. For $2k\ne1$ the left side is
regular at the generic point of that divisor. The position operator
is invertible and independent of $u$, so there is no pole.
Holomorphic extension removes the intersections. To retain the
exponential bound after dividing by the linear factors, restrict
to a line $u+\zeta a$ with all $a_j$ distinct. Between radii one
and two one can choose a circle a uniform positive distance from
the finitely many root moduli. The maximum principle on that disc
gives the bound at its center. Thus $G-H+W_NH$ satisfies the same
estimate on each of the reflected germs.

First take label differences a positive distance from the integers.
These distances are preserved by permutations and integral shifts.
Each reflection in~\eqref{rep:46-word} costs at most $1+C|m|$
in absolute row sum and the cyclic step translates one label by $m$.
For a product of $s$ factors the resulting majorant, up to a constant, is
\[
 \prod_{j=1}^s
 |\omega|^{m_j(m_j-1)/2}|z_j|^{m_j}
 (1+C|m_j|)^{N-1}\exp(A|m_j|).
\]
This is summable over $\mathbb Z^s$. Every divided difference
preserves holomorphy in the labels. At integrally related labels
use Cauchy circles of distinct small radii about the coordinates.
On their product all differences stay away from the integers.
The maximum principle gives normal convergence inside as well.
\end{proof}

The estimate is for one fixed position germ. It gives no uniform
bound for evaluations at $(mx,u/m)$ as $m$ varies.

%% file: sections/oval-7-rational-rs.tex
\section[Rational Ruijsenaars]{Trigonometric differential opers and rational Ruijsenaars}
\label{sec:oval7}
\subsection{Rational Ruijsenaars and action-angle duality}
In 1995 Ruijsenaars constructed action-angle maps exhibiting a duality
between the trigonometric Sutherland system and a rational
relativistic system \cite{HistRuijIII}. The actions of one give the
particle positions of the other. Feh\'er and Ayadi later obtained the
dual descriptions from two realizations of the same symplectic
reduction of a cotangent bundle \cite{HistFA}. This accounts for the
pairing of ovals~7 and~8 even though one Hamiltonian is rational in the
positions and the other is trigonometric.

There is a quantum counterpart on functions of the spectral
parameter. The Heckman-Opdam hypergeometric function satisfies
commuting differential equations in its argument. Van Diejen and
Emsiz derived its difference equation in the spectral variable
\cite{QLowDE}. In type $A$ the coefficients of the latter operator
are the rational Ruijsenaars weights. On the spin side, the
trigonometric Gaudin equations are related to XXX Bethe equations by
the discrete-differential bispectral construction of Mukhin, Tarasov
and Varchenko \cite{MirrorMTV}. The Zoo recovers the rational
particle characteristic polynomial from a logarithmic oper on
$\mathbb C^\times$ \cite{Zoo}. Its exponent at the origin keeps the
Gaudin twist in this description.

\par\smallskip\noindent\textbf{Summary of the results.}
The logarithmic oper of \cite{Zoo} gives the trigonometric Gaudin Bethe
equations and the rational Ruijsenaars level in every rank. The residue
at the origin fixes the Gaudin twist. At separated simple roots and
nonintegral exponent difference the root equations uniquely recover
the adjacent polynomial minor (Proposition~\ref{prop:rrs-mixed-inverse}). The top Wronskian interpolates
a unit shift of the additive twist coordinates, with the roots of the
affine cyclic components as multiplicative momenta
(Proposition~\ref{prop:rrs-unit-shift}). In this normalization the
particle matrix degenerates entry by entry to the rational
Calogero-Moser matrix (Section~\ref{sec:limit-7-9}). On the quantum
particle side, at regular multiplicity the normalized Heckman-Opdam
function with its center-of-mass character solves the joint
$\mathrm{GL}(N)$ difference equations in the spectral variables
(Proposition~\ref{prop:rrs-hypergeometric-kernel}, following \cite{QLowDE}).

The limit from oval~5 gives the ordered translations $U_i$ of the
graded Cherednik algebra. Their elementary symmetric functions
restrict to the rational Ruijsenaars family~\eqref{low:rrsrest}.
In the faithful polynomial module of Proposition~\ref{low:7-pbw},
for nonzero step $d$ and regular Dunkl multiplicity $k=c/d$, a
filtered change of basis takes $(U_i-1)/d$ to the rational Dunkl
operators (Proposition~\ref{low:7-pairing}). The joint polynomial
eigenspace for $e_r(U)=\binom Nr$ is the regular representation
of $S_N$ under the deformed reflections. Its invariant line and
the joint eigenspace of the individual translations both consist
of constants (Corollary~\ref{low:7-harmonics}).

\subsection{A regular singularity at the origin}
\label{sec:lower-seven}
Write $U=\mathbb P^1\setminus\{0,\infty\}$ and $D=z\partial_z$.
The differential $dz/z$ trivializes the log canonical line
$\Omega^1_{\mathbb P^1}(0+\infty)$. It is this trivialization that
makes the exponents into additive particle coordinates.

\begin{definition}
A logarithmic oper on $U$ with finite sites consists of a rank-$N$
bundle $E$, a connection $\nabla$ regular on $U$, and a complete
flag $0=L_0\subset L_1\subset\cdots\subset L_N=E$ of subbundles.
We require $\nabla_D L_i\subset L_{i+1}$ for $i<N$. The induced maps
$\beta_i:L_i/L_{i-1}\longrightarrow L_{i+1}/L_i$ must be generically
invertible. At a finite site $a$ of color $i$ we prescribe
$\operatorname{ord}_a\beta_i$ as its multiplicity in the site
polynomial $\Lambda_i$. The extension to $0$ and $\infty$ carries
the prescribed logarithmic connection.
A Miura oper includes a second, horizontal, complete flag.
A $G$-twist, $G=\operatorname{diag}(g_1,\ldots,g_N)$, specifies
the meromorphic gauge class of $d+G\,dz/z$. In the split Miura frame we
order its horizontal coordinate lines. Isomorphisms preserve the
connection, flags and prescribed local data.
\end{definition}

The split extension has residues $G$ at zero and $-G$ at infinity.
On a log branch its horizontal sections are $z^{-g_a}e_a$ and their
characters are distinct if $g_a-g_b\notin\mathbb Z$ for $a\ne b$.
Write $s=(s_1,\ldots,s_N)^{\mathsf t}$ for a local generator of
$L_1$. Iterating $\nabla_D$ gives the columns
$((D+g_a)^j s_a)_a$. Where they are independent, the first $i$ jets
span $L_i$. Saturation extends the span across its rank drops.
For $F_0=F_1=1$, the common site factors of the $i$-minors in
an adapted polynomial frame are
\[
 F_i=\prod_{j<i}\Lambda_j^{i-j},\qquad
 F_{i-1}F_{i+1}/F_i^2=\Lambda_i .
\]
Indeed the successive graded coefficients of the jets are
$1,\beta_1,\beta_1\beta_2,\ldots$. Taking their exterior product gives
the displayed multiplicities. The finite sites thus record
ramification of the cyclic flag at points where the connection itself
is regular.

For color $i$ take the jets of orders $0,\ldots,i-1$,
using the rows $I=\{1,\ldots,i\}$ or $\{1,\ldots,i-1,i+1\}$.
Divide each determinant by the Vandermonde
$\Delta_I(g)=\prod_{a<b,\ a,b\in I}(g_b-g_a)$. After
removing $F_i$, denote the two minors by $Q_i,U_i$. Take
$Q_0=1$ and absorb the prescribed top minor into $F_N$ so that
$Q_N=1$. We work on the nonresonant polynomial chart.

\begin{proposition}
For each $1\le i<N$ the normalized minors satisfy
\begin{equation}
 Q_i DU_i-U_i DQ_i+\delta_iQ_i U_i
 =\delta_i\Lambda_i Q_{i-1}Q_{i+1},\qquad \delta_i=g_{i+1}-g_i.
 \label{eq:lower-diffQQ}
\end{equation}
\end{proposition}
\begin{proof}
On a log branch $(D+g_a)^js_a=z^{-g_a}D^j(z^{g_a}s_a)$.
The derivative of a determinant of consecutive derivative
columns only has a contribution from its final column. Applying the
two-by-two minor identity to that extended jet matrix and restoring
the exponential row factors yields the extra $\delta_i Q_i U_i$.
The ratio of the four constant Vandermondes supplies the right
prefactor, and cancellation of the common site factors introduces $\Lambda_i$.
\end{proof}

Multiplying $U_i$ by a scalar gives the convention with unit
right-hand coefficient if preferred.

\begin{proposition}\label{prop:rrs-mixed-inverse}
Suppose $Q_i(0)\ne0$ and all zeros of $Q_i$ are simple, lie in $U$
and are disjoint from the sites and
the neighboring zeros, and $\delta_i\notin\mathbb Z$. For fixed
$Q_{i-1},Q_i,Q_{i+1}$ and $\Lambda_i$ there is a polynomial
$U_i$ solving \eqref{eq:lower-diffQQ} if and only if each root
$u=u_{ib}$ of $Q_i$ satisfies
\begin{equation}
 \frac{\delta_i-1}{u}
 +\sum_c\frac1{u-a_{ic}}
 -\sum_{(j,d)\ne(i,b)}\frac{C_{ij}}{u-u_{jd}}=0 .
 \label{eq:lower-trigroot}
\end{equation}
Here $Q_j$ and $\Lambda_i$ have roots $u_{jd}$ and $a_{ic}$
respectively, the latter counted with multiplicity, and $C$ is
the Cartan matrix of type $A_{N-1}$. The adjacent polynomial is unique.
\end{proposition}
\begin{proof}
Write $R=U_i/Q_i$ and $S=\Lambda_iQ_{i-1}Q_{i+1}$.
In a log branch the Wronskian equation is
\[
 d(z^{\delta_i}R)=\delta_i z^{\delta_i-1}S\,dz/Q_i^2.
\]
At $u$ the residue vanishes precisely when
$(\delta_i-1)/u+S'(u)/S(u)-Q_i''(u)/Q_i'(u)=0$.
The logarithmic derivatives give \eqref{eq:lower-trigroot}.
Conversely, choose the simple-pole part of $R$ at each $u$ to
match the double-pole term of $(D+\delta_i)R=\delta_i S/Q_i^2$.
The residue equation then matches the simple-pole term as well.
Subtract these principal parts. The remaining right side is a polynomial,
and $D+\delta_i$ has eigenvalue $k+\delta_i$ on $z^k$, $k\ge0$.
Inverting these scalars determines the polynomial part of $R$.
Then $Q_i R$ is polynomial. Nonresonance excludes a nonzero rational
homogeneous solution.
\end{proof}
The shift by $-1$ in \eqref{eq:lower-trigroot} comes from $dz/z$.
Equations (3.36)--(3.40) of \cite{Zoo} use a related normalization:
in the convention with Gaudin twist $\bar g_{i+1}-\bar g_i$ put
$\bar g_i=g_i-(i-1)$. The rank-two calculation below detects this
shift directly.

\subsection{The unit shift of the twist in the rational RS matrix}
\label{sec:rrs-particle-matrix}
Put $P=\operatorname{diag}(p_i)$ and $V(g)_{aj}=g_a^j$,
$0\le j<N$. Write $\ell_j^g$ for the cardinal polynomial of degree
less than $N$ with $\ell_j^g(g_i)=\delta_{ij}$. On the canonical
chart fix monic components $s_a=z-p_a$ with $p_a\in\mathbb C^\times$.
The ordered monic normalization removes their individual rescalings.

\begin{proposition}\label{prop:rrs-unit-shift}
For pairwise distinct $g_a$, the full polynomial Wronskian divided
by $\det V(g+1)$ equals $\det(zI-L_7)$, where
\[
 M(z)=z V(g+1)-P V(g),\quad
 L_7=P V(g)V(g+1)^{-1},\qquad (L_7)_{ij}=p_i\ell_j^g(g_i-1).
\]
In particular a prescribed monic top polynomial $\Lambda$ imposes
exactly the rational Ruijsenaars characteristic level in this chart.
\end{proposition}
\begin{proof}
Each entry of the jet matrix is
$(D+g_a)^j(z-p_a)=(g_a+1)^jz-g_a^jp_a$. Multiplication on the right by
$V(g+1)^{-1}$ gives $zI-L_7$. Translating all interpolation nodes by
one preserves the Vandermonde determinant. Evaluation of the cardinal
polynomial for the nodes $g+1$ at $g_i$ gives the entry formula.
\end{proof}
The $g_i$ are additive particle positions and the $p_i$ are
multiplicative momenta. Scaling $D$ by a constant $h$ replaces the shift $1$ by $h$.
The regularity and reconstruction statement is
\cite[Theorems 3.22--3.24]{Zoo} with the root convention above.
Conversely a tuple $(g,p)$ on the level gives the cyclic line
generated by $(z-p_a)_a$ and its jet flag wherever the prescribed ranks
hold. The principal minors recover the momenta recursively: once
$p_1,\ldots,p_{i-1}$ are known, the coefficient of $z^{i-1}$ in
the $i$th unnormalized principal minor depends linearly on $p_i$
with coefficient $-\Delta(g_1+1,\ldots,g_{i-1}+1,g_i)$.
This coefficient is nonzero on the nonresonant chart.
Formula~\eqref{eq:lower-principal-H} now uses $x_i=g_i$, $y_i=g_i-1$,
so the Vandermonde ratio is one. Its change under translations drops
out even when the shift is an arbitrary $h$. In that convention the
rank-one relation is $([X,L_7]-hL_7)_{ij}=p_i B_x(x_i-h)/B_x'(x_j)$.

\par\smallskip\noindent\textbf{Two particles.}
With $\delta=g_2-g_1$, evaluating the two Lagrange polynomials at
$g_i-h_7$ gives
\[
 L_7=\begin{pmatrix}
 (1+h_7/\delta)p_1 & -(h_7/\delta)p_1\\
 (h_7/\delta)p_2 & (1-h_7/\delta)p_2
 \end{pmatrix}.
\]
Its two diagonal weights tend to one at $h_7=0$, and its determinant
is $p_1p_2$ for every $h_7$. At the unit step used for the root
equation, the monic characteristic polynomial is
\[
 \Lambda(z)=(z-p_1)(z-p_2)+z(p_2-p_1)/\delta .
\]
At $u=p_1$ it gives
$\Lambda'(u)/\Lambda(u)=(1-\delta)/u$ on the regular locus. Thus the
root equation is exactly \eqref{eq:lower-trigroot}. The classical
Hamiltonians are $\operatorname{tr}L_7=p_1+p_2-(p_2-p_1)/\delta$
and $\det L_7=p_1p_2$. The same source roots appear as their fixed
elementary symmetric values.

\subsection{The rational differential limit to oval 9}
\label{sec:limit-7-9}
Set $z=1+au$, $p_i=1+aB_i$ and $h_7=ah$, keeping the distinct
positions $g_i$, the additive momenta $B_i$ and $h$ fixed. The
generator $g_i+h_7 z\partial_z$ becomes
$g_i+h(1+au)\partial_u$. Acting on the rescaled component
$(z-p_i)/a=u-B_i$ gives the rational jets of oval~9 as $a\to0$.
For the particle matrix write $\ell_j^g(v)=
\prod_{k\ne j}(v-g_k)/(g_j-g_k)$. Since $(L_7)_{ij}
=(1+aB_i)\ell_j^g(g_i-ah)$, Taylor expansion gives
\[
 \lim_{a\to0}\frac{(L_7-I)_{ij}}{a}
       =B_i\delta_{ij}-h(\ell_j^g)'(g_i).
\]
This is the rCM matrix in the interpolation frame. Setting the spectral
variable to $1+au$ and dividing the determinant by $a^N$ therefore
retains the entire rational characteristic polynomial.

\subsection{Quantum rational Ruijsenaars and the dual hypergeometric equation}
\label{sec:quantum-7}
The particles of oval~7 move on a line and their momenta act by finite
translations. This is the limit of \eqref{eq:qlow-macdonald} in the
position direction. Put $X_i=e^{b x_i}$, $q_{\rm s}=e^{b d}$ and
$t=e^{b c}$, with $d\ne0$. As $b\to0$ the action of $T_i$ on $x_i$
is exactly $x_i\mapsto x_i+d$, while
$(tX_i-X_j)/(X_i-X_j)\to(x_i-x_j+c)/(x_i-x_j)$.
The resulting commuting Hamiltonians have a common eigenfunction
$F$ satisfying
\begin{equation}
 (R_r F)(x)=\sum_{|I|=r}\prod_{i\in I,\,j\notin I}
 \frac{x_i-x_j+c}{x_i-x_j}\,
 F\!\left(x+d\sum_{i\in I}e_i\right)
 =e_r(e^{y_1},\ldots,e^{y_N})F(x).
 \label{eq:qlow-rrs}
\end{equation}
Here $e_i$ in the shifted argument denotes a coordinate vector and
$y_j$ are logarithms of the spectral parameters. Commutativity also
follows coefficientwise by taking the limit off the collision
hyperplanes and their relevant translates in the Macdonald
commutators. At symbol level one replaces each translation by $p_i$.
The position shift in the interpolation matrix of this section is $-h$,
so its coupling in \eqref{eq:qlow-rrs} is $c=-h$.

Put $u=x/d$, $k=c/d$, $\bar u=N^{-1}\sum_i u_i$ and
$u_i^0=u_i-\bar u$. Use the same superscript for $y$.
We use the normalized type-$A_{N-1}$ Heckman-Opdam function, initially
at real $k\ge0$, and its meromorphic continuation in $k$. In this
subsection regularity of $k$ means that this normalized kernel is
holomorphic in $k$ as a normalized analytic germ at $y=0$.
The chamber resonance conditions on $u$ are stated in
Section~\ref{sec:quantum-8}.

\begin{proposition}\label{prop:rrs-hypergeometric-kernel}
Let $d\ne0$ and $c=kd$ with $k$ regular. Write $F_{u^0}^{(k)}(y^0)$
for the Weyl-invariant hypergeometric function on the trace-zero
space, normalized by $F_{u^0}^{(k)}(0)=1$. Then
\[
 \Phi(x,y)=e^{\bar u\sum_i y_i} F_{u^0}^{(k)}(y^0)
\]
is a normalized joint $\mathrm{GL}(N)$ solution of \eqref{eq:qlow-rrs}
where the displayed coefficients are defined.
\end{proposition}
\begin{proof}
The fundamental weights of $A_{N-1}$ are minuscule. For weight $r$ the
orbit consists of the vectors $\sum_{i\in I}e_i-(r/N)\sum_{i=1}^N e_i$,
$|I|=r$. The spectral difference formula of van Diejen and Emsiz
assigns to this translation the product of
$1+k/(u_i-u_j)$ over the crossing pairs. Reinserting the scalar character
therefore gives \eqref{eq:qlow-rrs}, including the full translation
at $r=N$ \cite[Theorem~1 and \S4.2]{QLowDE}. The meromorphic identity
extends from $k\ge0$ to regular complex $k$.
\end{proof}
The normalization singles out the Weyl-invariant analytic germ in the
joint \emph{differential} problem in $y$ at the origin. In the difference
problem alone any function of $x$ that is $d$-periodic in each coordinate
can multiply a solution without changing its eigenvalues. The shared
kernel realizes the reflection $7\leftrightarrow8$.

\subsubsection{The joint character and its partition specializations}
Write $\mathcal F_k(u,y)=\Phi(du,y)$ and $Y_i=e^{y_i}$. The joint
difference character has generating polynomial
\[
 \sum_{r=0}^N(-v)^r R_r\Phi(x,y)=\prod_{i=1}^N(1-vY_i)\Phi(x,y),
 \qquad R_0=1 .
\]
In $y$ the same function has Harish-Chandra character $p\mapsto p(u)$
for symmetric polynomials $p$. Fix the chamber
$\operatorname{Re}y_1>\cdots>\operatorname{Re}y_N$ on the logarithmic
cover. Let $Q_+$ be the monoid generated by $e_i-e_{i+1}$ and put
$\rho_i=k(N+1-2i)/2$. For nonresonant $u$ the local branches are
\[
 e^{\langle wu-\rho,y\rangle}
 \sum_{\gamma\in Q_+}A_\gamma(wu,k)e^{-\langle\gamma,y\rangle},
 \qquad w\in S_N,\qquad A_0=1 .
\]
Their Weyl-invariant combination extends to the normalized germ above.
Section~\ref{sec:quantum-8} gives the coefficient recursion.

At $u=\rho+\lambda$, with $\lambda$ a partition of length at most $N$,
the regular specialization is
\[
 \mathcal F_k(\rho+\lambda,y)=
 \frac{P_\lambda^{(1/k)}(Y_1,\ldots,Y_N)}{P_\lambda^{(1/k)}(1^N)} .
\]
This is the Jack specialization \cite[Ch.~VI, \S10]{MacdonaldBook}.
The ratio is taken where defined or by a regular limit. Adding a
common integer to the parts multiplies the wave by the corresponding power
of $\prod_iY_i$, which also covers dominant integral signatures.
For $\lambda=(1,0,\ldots,0)$ the ratio is $\sum_iY_i/N$.
On this spectral lattice \eqref{eq:qlow-rrs} is the minuscule Pieri
relation. It shifts $u$ among neighboring weights while the polynomial
has variables $Y_i$.

There is a simple degree restriction in the particle coordinates $x$.
Under $x\mapsto Lx$ for generic fixed $x$ and $L\to\infty$, each
coefficient of $R_r$ tends to one and every translate of a polynomial
has the same highest homogeneous part. Comparing leading terms forces
the eigenvalue of $R_r$ on any nonzero polynomial joint eigenstate to
be $\binom Nr$. Multiplication by $e^{a\sum_i x_i}$ multiplies this
character by $e^{adr}$. At special integral couplings there are also
bispectral Baker-Akhiezer waves with a prescribed exponential and a
finite algebraic factor \cite{ChalykhBispectral}.

For two particles let $s=(x_1+x_2)/2$, $v=x_1-x_2$ and
$\Phi=e^{s(y_1+y_2)/d} f(v)$. The center equation is then automatic,
while the first Hamiltonian reads
\[
 (1+c/v)f(v+d)+(1-c/v)f(v-d)
   =2\cosh\big((y_1-y_2)/2\big)f(v).
\]
The apparent pole at $v=0$ cancels on even analytic solutions. For
$c=0$ the hypergeometric kernel gives the symmetric free wave
$\cosh(v(y_1-y_2)/(2d))$. The same difference equation also admits
solutions with other analytic or asymptotic conditions.

\subsubsection{The dual affine Yangian and its finite-rank quotient}
\label{sec:oval7-yangian}
The label \emph{dual} $\DiamondYangian$ at oval~7 records which
variables play the role of positions in the spectral problem.
The Heckman-Opdam function above satisfies differential
equations in $y$ at oval~8 and rational difference equations in $x$
at oval~7. There is an algebraic construction of the latter operators
for every particle number $N$.

For the unframed Jordan quiver with gauge group $\mathrm{GL}(N)$, let
$\mathcal A_N$ be the quantized Coulomb branch and let
$H_N^{\mathrm{gr}}$ be the graded (trigonometric) Cherednik algebra.
Write $e=|S_N|^{-1}\sum_{w\in S_N}w$ for the symmetrizer. Kodera and
Nakajima identify $\mathcal A_N$ with $eH_N^{\mathrm{gr}}e$ and
construct the surjection
\begin{equation}
 \left.\DiamondYangian\right|_{\omega=N}
   \overset{\rho_N}{\twoheadrightarrow}\mathcal A_N
   \simeq eH_N^{\mathrm{gr}}e .
 \label{eq:rrs-yangian-quotient}
\end{equation}
Their central convention is $h_0=0$ and $h_1=\omega$,
where $\omega$ specializes to the particle number
\cite[Theorem~1.1 and Proposition~6.12]{Oval7KN}.
Their rational difference realization makes the connection to the
particle Hamiltonians explicit. In their notation take $w_i=x_i$,
$\hbar=d$ and $t_{\mathrm{KN}}=\epsilon=-c$, and put
$(T_i^\pm F)(x)=F(x\pm d\,e_i)$. The lowest positive and negative
Yangian generators act by
\[
\begin{aligned}
 \rho_N(e_0)&=\sum_i\prod_{j\ne i}
    \frac{x_i-x_j+c}{x_i-x_j}\,T_i^+=R_1,\\
 \rho_N(f_0)&=\sum_i\prod_{j\ne i}
    \frac{x_i-x_j-c}{x_i-x_j}\,T_i^- .
\end{aligned}
\]
More generally their operators $E_r[1]$ are exactly the $R_r$ in
\eqref{eq:qlow-rrs}, with the same coefficient for every subset of
size $r$ \cite[(1.4)]{Oval7KN}. In particular $E_N[1]$ translates all
particles and has eigenvalue $\exp(\sum_j y_j)$.

The large-rank entry comes from the stable spherical degenerate DAHA
of Schiffmann and Vasserot and its central extension $\mathbf{SH}^{\mathbf c}$
\cite{Oval7SV}. Arbesfeld and Schiffmann give a presentation by generators
and relations \cite{Oval7AS}. Tsymbaliuk gives the current presentation
of the affine Yangian and its relation to the quantum toroidal algebra
\cite{AtlasTsy}. Formula~\eqref{eq:rrs-yangian-quotient} gives the rank-$N$
spherical action as a quotient of the specialized affine Yangian.
The two realizations of $H_N^{\mathrm{gr}}$ in \cite[\S4]{Oval7KN}
explain the reflection at finite rank. One acts by trigonometric Dunkl
operators and the other by rational difference and reflection operators.
On symmetric functions these give the two sides of the
Heckman-Opdam eigenvalue problem above.

\input{sections/rep-lower-7}

%% file: sections/rep-lower-7.tex
\subsection{The degenerate double affine Hecke algebra in additive coordinates}
\label{low:7}
The limit $5\to7$ can be taken before forming the commuting
Hamiltonians. It replaces multiplication by $X_i$ with multiplication
by an additive variable $w_i$ and retains an invertible translation
lattice. The resulting algebra is the graded Cherednik algebra
$H_N^{\mathrm{gr}}$ of Section~\ref{sec:oval7-yangian}, also called
the trigonometric or degenerate double affine Hecke algebra.
We use the conventions of \cite[\S4]{Oval7KN} with
$\hbar=d$ and $t_{\rm KN}=-c$. The sign of $c$ matters when
comparing the two modules on opposite sides of the diamond.

Already for an affine Hecke algebra, taking an infinitesimal
neighborhood in the commutative torus leads to graded relations
\cite{LowLusztig}. In the present double affine setting the other
lattice survives. This is why translation operators still occur in
the graded algebra. In type $A$ the relation to quantized affine
Schur algebras and the corresponding monodromy functor give another
way to compare these representation categories
\cite{LowVVSchur,LowLiu}. Here the difference representation allows
us to compute the spherical operators directly.

\subsubsection{The ordered coordinates}
Let $s_i^w$ permute the variables $w_i,w_{i+1}$.
On the polynomial ring in the $w_i$ define
\begin{align}
 S_i&=s_i^w-\frac{c}{w_i-w_{i+1}}(s_i^w-1),&
 (\pi f)(w)&=f(w_2,\ldots,w_N,w_1+d).
 \label{low:demazure}
\end{align}
The quotient is regular on polynomials. The $S_i$ satisfy the
symmetric group relations and
\[
 S_i w_i=w_{i+1}S_i+c,\qquad
 S_i w_{i+1}=w_i S_i-c,\qquad
 \pi w_N=(w_1+d)\pi .
\]
For $i<N$ one has $\pi w_i=w_{i+1}\pi$. Set
\[
 U_1=\pi S_{N-1}\cdots S_1,\qquad U_{i+1}=S_iU_iS_i.
\]
The $U_i$ generate a commuting lattice of translations in the
extended affine Weyl group. The algebra has a presentation by
the commuting $w_i$, the commuting $U_i^{\pm1}$ and the finite
symmetric group with simple generators $S_i$. The group acts
by permutation on $U$, with the displayed cross relations on $w$
and commutation at the remaining indices. Writing $S_{ij}$ for
its transposition, the mixed commutators in addition are
\begin{equation}
 [w_i,U_j]=
 \begin{cases}
 c\,U_{\min(i,j)}S_{ij},&i\ne j,\\
 -dU_i-c\displaystyle\sum_{a<i}U_a S_{ai}
       -c\displaystyle\sum_{a>i}U_i S_{ia},&i=j .
 \end{cases}
 \label{low:graded}
\end{equation}
This is the presentation in \cite[(4.2a)--(4.2e)]{Oval7KN}.
The polynomial action \eqref{low:demazure} is faithful
\cite{LowCheBook,Oval7KN}. Here the symmetrizer $e$ averages the
products of the $S_i$. Its image consists of the ordinary symmetric
polynomials, since $S_i-1=(1-c/(w_i-w_{i+1}))(s_i^w-1)$.

\begin{proposition}[The graded ordered basis]\label{low:7-pbw}
For $d\ne0$ the elements
\[
 w^\alpha S_\sigma U^\beta,\qquad
 \alpha\in\mathbb Z_{\ge0}^N,\quad \sigma\in S_N,\quad
 \beta\in\mathbb Z^N ,
\]
are a basis. The difference representation is induced from the
trivial character $S_i=U_j=1$ of the extended affine Weyl group.
Its restriction to the spherical algebra on symmetric polynomials
is faithful.
\end{proposition}
\begin{proof}
The cross relations move polynomials in $w$ to the left. In the
group part use $S_\sigma U^\beta$ for a permutation followed by a
translation. In the rational difference representation write each
group element as a reduced affine word times a power of $\pi$.
Each simple factor is the sum of a rational multiple of the
corresponding reflection and a scalar multiplication. At node zero
use the conjugate by $\pi$ of the finite formula. Thus the full
reflection word has nonzero rational coefficient, a product of
translates of the coefficients $1-c/(w_i-w_{i+1})$. Omitting any of
its simple factors gives strictly smaller affine length. Among a
finite set of group elements take the ones of maximal length. Their
full graphs are distinct, since $d\ne0$, and interpolation at a
generic $w$ separates them. Descending in length gives independence.

Every group generator fixes the constant polynomial. The ordered
basis then identifies the induced module with the polynomials in
$w$. Finally a spherical word that vanishes on symmetric polynomials
vanishes on all polynomials by its right projector.
\end{proof}

The affine presentation also describes exchange of adjacent
coordinate characters. With $a=w_i-w_{i+1}$ one has
\[
 (aS_i-c)f(w)=(s_i^w f)(w)(aS_i-c),\qquad
 (aS_i-c)^2=c^2-a^2 .
\]
Indeed $aS_i-c=(a-c)s_i^w$ in \eqref{low:demazure}.
The inverse exchange has exceptional hyperplanes $a=\pm c$.
These differ from $a=0$, where the original $S_i$ is regular on
polynomials.

For two particles put $v=w_1-w_2$ and let $f$ be symmetric.
Then $U_1f=\pi f=T_1^+f$ and
\[
 U_2f=S_1\pi f=
 (1-c/v)T_2^+f+(c/v)T_1^+f .
\]
Thus $(U_1+U_2)f=R_1f$ and $U_1U_2f=\pi^2f=R_2f$.
The apparent pole in the first equation cancels at the fixed
hyperplane of the transposition.

\subsubsection{Degenerating the Bernstein generators}
For arbitrary $N$ set
\[
 X_i=\exp(bw_{N+1-i}),\qquad Q=e^{bd},\qquad t=e^{bc}.
\]
The reversal of the indices makes the cyclic element in
\eqref{low:hecke} tend to $\pi$ of \eqref{low:demazure}.
The coefficient of $s_i-1$ tends to
$1-c/(w_{N-i}-w_{N+1-i})$. Hence $\mathsf T_i$ and
$\mathsf T_i^{-1}$ both tend to $S_{N-i}$.
The last letter $Y_N$ in \eqref{low:Y} tends to $U_1$.
The relation $\mathsf T_iY_{i+1}\mathsf T_i=tY_i$ then gives
$Y_i\to U_{N+1-i}$. Applying \eqref{low:macrest} yields
\begin{equation}
 \left.e_r(U_1,\ldots,U_N)\right|_{\rm sym}
 =\sum_{|I|=r}\prod_{i\in I,\,j\notin I}
   \frac{w_i-w_j+c}{w_i-w_j}\prod_{i\in I}T_i^+=R_r .
 \label{low:rrsrest}
\end{equation}
Here $w_i=x_i$ and $T_i^+$ translates $w_i$ by $d$.
One can take the limit on germs at distinct points away from the
finitely many translated diagonals occurring in each expression.
The equality then extends as an equality of rational difference
operators. This gives the finite-rank image of the whole minuscule
family in \eqref{eq:rrs-yangian-quotient}. Its reflected algebra
of symmetric polynomials in $w$ acts by multiplication. In
Section~\ref{low:8} the latter algebra supplies differential
Hamiltonians, and the former acts by multiplication.

\subsubsection{Translation and the polynomial filtration}
The polynomial module has a distinguished joint character of the
translation algebra. We describe the operators on the entire
filtration about this character. For the degree argument compare
the shifted Jack construction of Kakei, Nishizawa, Saito and
Takeyama \cite[\S2.2, Proposition~3]{LowKNST}.

Keep $c=kd$, and write $\mathcal D_i$ for the rational Dunkl
operators of Section~\ref{sec:quantum-9} in the variables $w$.
Set
\[
 \nabla_i=\frac{U_i-1}{d},\qquad \ell(f)=(ef)(0).
\]
The $\nabla_i$ lower total degree by at least one. On a homogeneous
polynomial of degree $m$ their components of degree $m-1$ are
$\mathcal D_i$. Indeed the formulas for $U_i$ are homogeneous of
degree zero when $w,c,d$ are scaled together. Expanding the finite
translation on polynomials gives a polynomial in $d$ with constant
term the identity. The calculation of its first derivative in
\eqref{low:twopaths} gives the assertion. The average in $\ell$
uses the deformed permutations $S_i$. Evaluation at zero alone
need not be invariant under these permutations.

\begin{proposition}\label{low:7-pairing}
Suppose the rational multiplicity $k$ is regular in the sense of
Section~\ref{sec:quantum-9}. There is a unique filtration-preserving
linear isomorphism $V$ of the polynomial ring, inducing the identity
on the associated graded, such that
\begin{equation}
 V\nabla_i=\mathcal D_i V,\qquad VS_i=s_i^w V,\qquad
 (Vf)(0)=\ell(f).
 \label{low:7-V}
\end{equation}
On symmetric polynomials this gives
\[
 V R_r=e_r(1+d\mathcal D_1,\ldots,1+d\mathcal D_N)V.
\]
On $\mathbb C[w]^{S_N}$ the simultaneous eigenspace of the
$R_r$ is the constant line, with eigenvalues $\binom Nr$.
\end{proposition}
\begin{proof}
For a polynomial $p$ in auxiliary variables define $Vf$ by
\begin{equation}
 \big(p(\mathcal D)Vf\big)(0)=\ell\big(p(\nabla)f\big).
 \label{low:7-pair}
\end{equation}
On each homogeneous degree the pairing on the left is
nondegenerate by Lemma~\ref{low:9-pairing}. For $\deg f\le m$
the right side vanishes on homogeneous $p$ of degree greater
than $m$, and in degree $m$ it is the pairing with the top
component of $f$. Thus \eqref{low:7-pair} defines a triangular
isomorphism with identity diagonal.

Inserting a coordinate times $p$ proves the first intertwining
identity. Conjugation permutes both lists of commuting operators,
and $\ell$ is $S_i$-invariant. This proves the second identity.
The constant test polynomial gives the third. Conversely the
first and third imply \eqref{low:7-pair}, proving uniqueness.
The spherical assertion follows from \eqref{low:rrsrest}.

On polynomials of bounded degree the operators $\nabla_i$ lower
degree, so the only possible character of the $e_r(U)$ is
$\binom Nr$. If $f$ is a joint eigenvector on the symmetric
summand, then $Vf$ is symmetric and annihilated
by all symmetric polynomials of positive homogeneous degree in
$\mathcal D$. The invariant pairing of Lemma~\ref{low:9-pairing}
forces every positive-degree component of $Vf$ to vanish.
Since $V1=1$ the result follows.
\end{proof}

For example, for $N=2$ put $v=w_1-w_2$, $s=w_1+w_2$.
One obtains
\[
 Vv=v+c,\qquad Vs=s,\qquad V(v^2)=v^2+(d+2c)s .
\]
Indeed $\nabla_1(v^2)=2v+d$ and $\nabla_2(v^2)=-2v+4c+d$,
and $S_1 v=-v+2c$ gives $\ell(v)=c$. These determine the
displayed expressions with the constant term fixed by $\ell$.
On the full polynomial ring $v-c=V^{-1}v$ and $1$ have the
same pair of eigenvalues $(2,1)$ for $U_1+U_2$ and $U_1U_2$.
The generator $S_1$ acts on them by $-1$ and $1$, respectively.
The restriction in~\eqref{low:rrsrest} is essential. Applying
the scalar formula outside the symmetric summand gives
\[
 R_1(v-c)=2(v-c)+\frac{2cd}{v},
 \qquad (U_1+U_2)(v-c)=2(v-c).
\]
For $c=0$ the two-variable
map separates into the usual one-variable maps taking
$\prod_{a=0}^{m-1}(w_i-ad)$ to $w_i^m$.
Section~\ref{low:8} uses $V$ to compare the Taylor coefficients of
the joint wave with the rational kernel.

\begin{corollary}[Multiplicity on ordered polynomials]\label{low:7-harmonics}
Let $d\ne0$, $c=kd$ and $k$ be regular for the rational Dunkl
operators. Write $\mathcal H_k$ for the space of Dunkl harmonics,
the polynomials annihilated by every symmetric homogeneous polynomial
of positive degree in the $\mathcal D_i$. On the full polynomial ring
\[
 \bigcap_{r=1}^N\ker\left(e_r(U)-\binom Nr\right)=V^{-1}\mathcal H_k .
\]
This space carries the regular representation of $S_N$ under the
$S_i$. Its dimension is $N!$ and its invariant line consists of
constants. The simultaneous eigenspace of the individual $U_i$ is
also the constant line.
\end{corollary}
\begin{proof}
Under $V$ the operators $U_i$ become $1+d\mathcal D_i$. The
affine change of variables $u_i=1+d w_i$ identifies the ideal
of symmetric polynomials vanishing at $(1,\ldots,1)$ with the
one vanishing at zero. This proves the displayed equality.
For the individual $U_i$, degree lowering forces eigenvalue one,
and the common kernel of the $\mathcal D_i$ consists of constants
by regularity.

Put $A=\mathbb C[w]$ and $I=(e_1(w),\ldots,e_N(w))$ in $A$.
The pairing of Lemma~\ref{low:9-pairing} identifies $\mathcal H_k$
with the graded dual of the coinvariant ring $A/I$, equivariantly
for ordinary permutations. Indeed orthogonality to all $p e_r$
is equivalent to $e_r(\mathcal D)f=0$, by testing against every $p$.

To compute this representation, replace $e_r(w)=0$ by
$e_r(w)=e_r(a)$ for distinct numbers $a_1,\ldots,a_N$.
Both quotients have dimension $N!$. In either case adjoin the
ordered roots of the monic polynomial with the prescribed
elementary coefficients, dividing out the corresponding linear
factor after each adjunction. The successive monic equations have
degrees $N,N-1,\ldots,1$, and comparison of coefficients gives
exactly the indicated quotient. For distinct roots the quotient
is the function space on their $N!$ orderings. Its associated
graded for total degree is a quotient of $A/I$, hence equals it
by dimension. The filtration splits as an $S_N$-module by averaging.
Thus $A/I$ and its dual are regular representations. Finally
$VS_i=s_i^wV$ transports the action to the stated eigenspace.
\end{proof}

The sign line has the explicit generator
\[
 V^{-1}\!\left(\prod_{i<j}(w_i-w_j)\right)
   =\prod_{i<j}(w_i-w_j-c).
\]
The product on the right changes sign under each $S_i$ by
\eqref{low:demazure}. Its image under $V$ is alternating with
leading term the Vandermonde. Every alternating polynomial is
divisible by the Vandermonde, so there can be no lower terms.
The same degree argument shows that the Vandermonde is harmonic.

\subsubsection{The first correction to the polynomial basis}
Write $\bar w=N^{-1}\sum_i w_i$ and
$q(w)=\sum_i(w_i-\bar w)^2$. At $N=2$ one obtains
\[
 Vw_1=w_1+c/2,\quad Vw_2=w_2-c/2,\qquad
 V(w_1-w_2)^2=(w_1-w_2)^2+(d+2c)(w_1+w_2).
\]
In every rank the formulas are
\begin{equation}\label{low:7-quadratic}
 Vw_i=w_i+\tfrac12(N+1-2i)c,\qquad
 Vq(w)=q(w)+\frac{N-1}{N}(1+Nk)d\sum_iw_i .
\end{equation}
Indeed $VS_i=s_i^w V$ forces the successive constants in
$Vw_i-w_i$ to differ by $c$. Their sum is zero by the normalization
on symmetric polynomials. The correction to $q$ is symmetric, of
degree at most one and zero at the origin. Since $q$ is symmetric,
$U_1q=q(w+d\epsilon_1)$, with $\epsilon_1$ the first coordinate
vector. Applying $V$ to
$\nabla_1q=2(w_1-\bar w)+(1-1/N)d$ and comparing with
$\mathcal D_1 Vq$ gives the second identity. Thus even for a
translation-invariant quadratic polynomial the lower degree term
of the intertwiner involves the center of mass.

%% file: sections/oval-8-trigonometric-cm.tex
\section[Trigonometric Calogero-Moser]{Additive difference opers and trigonometric Calogero-Moser}
\label{sec:oval8}
\subsection{Sutherland's circle model and the XXX spectrum}
\label{sec:tcm-xxx-spectrum}
In the early 1970s Sutherland solved the quantum problem of particles on a circle with
inverse sine-square interaction \cite{HistSuth}. Factoring out the
ground state leaves an operator on symmetric polynomials in the
exponentiated positions. Its polynomial eigenbasis is given by Jack
functions \cite{QLowJack}. Moser's isospectral description of
the classical trigonometric model placed it alongside the rational
inverse-square system \cite{HistMoser}. Olshanetsky and Perelomov
obtained explicit solutions of the trigonometric and hyperbolic
systems from geodesic flows on symmetric spaces \cite{HistOPTrig}.
Negu\c{t} later
realized the quantum Calogero-Sutherland eigenvalue problem in the
equivariant geometry of Laumon spaces \cite{QLowNegut}.

Bethe's 1931 calculation for the isotropic Heisenberg chain gave
the original coordinate Bethe ansatz \cite{HistBethe}. The
inhomogeneous XXX chain used here has an additive spectral parameter
and individual site parameters. Its bispectral relation to
trigonometric Gaudin is realized by spaces of quasi-polynomials and
quasi-exponentials \cite{MirrorMTV}. For the canonical oper in the
Zoo, taking an additive translate of each cyclic component gives the
XXX root equation, while the top Wronskian gives the trigonometric
Calogero-Moser level \cite{Zoo}.

\par\smallskip\noindent\textbf{Summary of the results.}
The additive difference oper of \cite{Zoo} gives the XXX Bethe
equations through its adjacent Wronskians
(Proposition~\ref{prop:tcm-additive-qq}). Its top Wronskian is the
characteristic polynomial of the trigonometric Calogero-Moser matrix
at distinct nonzero multiplicative twist coordinates
(Proposition~\ref{prop:tcm-top-particle}). We follow the coalescence
of these coordinates to the rational oper jets and particle matrix in
Section~\ref{sec:limit-8-9}. For the quantized particle problem,
Theorem~\ref{thm:tcm-laumon-chamber} recalls how equivariant integrals
on ordinary Laumon spaces produce the Schr\"odinger chamber wave at
generic spectral weight \cite{QLowNegut}.

In the second realization of the graded Cherednik algebra of
oval~7, $U_i$ acts by multiplication by $X_i$ and $w_i$ by the
differential-reflection operator $-d\,\mathsf Z_i$ of~\eqref{low:trig}.
Symmetric polynomials in the centered $\mathsf Z_i$ give the
trigonometric Calogero-Moser integrals on invariants, with the
quadratic shift in~\eqref{low:square}. At generic multiplicity
the ordered Jack eigenvectors with a given symmetric character
are indexed by the distinct permutations of a signature.
Their span contains one invariant Jack line
(Proposition~\ref{low:8-spectrum}). Proposition~\ref{low:kernel}
identifies the anti-involution that transfers the entire spherical
action through the Heckman-Opdam kernel. At the common origin
Proposition~\ref{low:8-taylor} relates the Taylor coefficients of
this kernel to the rational Dunkl kernel coefficientwise at finite
translation step.

\subsection{Translation on the affine line}
\label{sec:lower-eight}
Fix an integer $N\ge2$ and $T(z)=z+\epsilon$ on $\mathbb P^1$, with
$\epsilon\in\mathbb C^\times$. We use inverse transport, so that a
translated vector can be compared to a vector at $z$.

\begin{definition}
An \emph{additive difference oper} of rank $N$ consists of a vector
bundle $E$ on $\mathbb P^1$, a meromorphic isomorphism $A:T^*E\to E$,
and a full flag of subbundles $0=E_0\subset E_1\subset\cdots\subset E_N=E$.
On the regular locus $A(T^*E_i)\subset E_{i+1}$. If $G_i=E_i/E_{i-1}$,
the induced maps $T^*G_i\to G_{i+1}$ are generically isomorphisms.
In a fixed regular frame on $\mathbb A^1$, prescribed finite regular
singularities of color $i$ mean that the $i$th map is holomorphic and
its zero divisor is that of the monic site polynomial $\Lambda_i$.
We fix the polynomial degrees and the leading terms at infinity, the
unique fixed point of $T$. Isomorphisms preserve the transport and flag.
\end{definition}

\begin{definition}
A \emph{Miura structure} is a second full flag preserved by $A$.
A \emph{$Z$-twist} is a meromorphic gauge in which $A$ has the constant
matrix $Z=\operatorname{diag}(\xi_1,\ldots,\xi_N)$. We use distinct,
nonzero $\xi_i$ and the ordered coordinate flag in this frame. The
determinant-one case imposes $\prod_i\xi_i=1$.
\end{definition}

Let $s=(s_1,\ldots,s_N)^{\mathsf T}$ generate the cyclic line in the
polynomial frame. Its flag $E_i$ is the saturation of the span of the
first $i$ columns of $M_{aj}(z)=\xi_a^j s_a(z+j\epsilon)$, $0\le j<N$.
Choose a primitive generator, so its entries have no common finite zero.
Saturation extends the generically defined span across a site where its
unnormalized wedge vanishes. For $|I|=i$, let $C_I$ be the minor on
rows $I$ and columns $0,\ldots,i-1$, and order their indices increasingly. Put
$\Delta_I=\prod_{a<b,\,a,b\in I}(\xi_b-\xi_a)$.
The common monic site factor is
\[
 F_i(z)=\prod_{j<i}\prod_{r=0}^{i-j-1}\Lambda_j(z+r\epsilon).
\]
A zero in the map $T^*G_j\to G_{j+1}$ occurs in the $i$-fold wedge
at each of the shifts $0,\ldots,i-j-1$. On the regular polynomial
chart these prescribed factors exhaust its common divisor.
Write $Q_i$ and $U_i$ for $C_I/(F_i\Delta_I)$ with row sets
$I=\{1,\ldots,i\}$ and $I=\{1,\ldots,i-1,i+1\}$, respectively.
Normalize $Q_0=Q_N=1$ and put
$R_i(z)=\Lambda_i(z)Q_{i-1}(z+\epsilon)Q_{i+1}(z)$.

\begin{proposition}\label{prop:tcm-additive-qq}
For $1\le i<N$ the normalized minors satisfy
\[
 \xi_{i+1}Q_i(z)U_i(z+\epsilon)-\xi_i Q_i(z+\epsilon)U_i(z)
       =(\xi_{i+1}-\xi_i)R_i(z).
\]
Suppose the $Q_i$ have simple roots, and at every root $u$ of $Q_i$
the values $Q_i(u\pm\epsilon)$, $R_i(u)$ and $R_i(u-\epsilon)$ are
nonzero. Then a polynomial $U_i$ solving this identity exists if
and only if the XXX equations hold at all these roots, namely
\[
 \frac{R_i(u)}{R_i(u-\epsilon)}
   =-\frac{\xi_i}{\xi_{i+1}}\frac{Q_i(u+\epsilon)}{Q_i(u-\epsilon)} .
\]
For fixed $Q_i,R_i$ this polynomial is unique.
\end{proposition}
\begin{proof}
Apply the adjacent-minor determinant identity to the first $i+1$ rows
and columns. Removing the first column translates the remaining entries
by $\epsilon$ and contributes a factor $\xi_a$ on each retained row.
Dividing by the two Vandermondes leaves the coefficient
$\xi_{i+1}-\xi_i$. The ratio of the common site factors is
$F_{i+1}(z)F_{i-1}(z+\epsilon)/(F_i(z)F_i(z+\epsilon))=\Lambda_i(z)$
with $F_0=1$. Evaluation at $u,u-\epsilon$ gives the root equation.

Conversely, divide the identity by $Q_i(z)Q_i(z+\epsilon)$ and put
$V=U_i/Q_i$. Its left side becomes $\xi_{i+1}V(z+\epsilon)-\xi_iV(z)$.
A pole of $V$ at $u$ contributes residues in ratio $-\xi_i/\xi_{i+1}$
at $u,u-\epsilon$. The root equation gives exactly this ratio on the
right. Subtract the corresponding simple fractions from $V$. The
remaining equation has polynomial right side, and the difference
operator on polynomials is triangular with nonzero diagonal
$\xi_{i+1}-\xi_i$. This constructs $V$ and hence $U_i$ uniquely.
\end{proof}

With fixed degrees, the prescribed behavior at infinity and the
nondegeneracy conditions of \cite[Theorems 2.14--2.16]{Zoo}, the
simultaneous polynomial relations recover the twisted Miura oper.
The adjacent-minor identity above uses the first $i$ rows for the
principal minor, which fixes the twist ratio in the root equation.

\subsection{The top Wronskian and trigonometric particles}
In the canonical chart $s_a(z)=z-p_a$ and the site polynomial
$\Lambda(z)=\prod_{j=1}^N(z-a_j)$ is prescribed at the top.
Write $V_{aj}=\xi_a^j$, $0\le j<N$, $\Delta(\xi)=\det V$,
$P=\operatorname{diag}(p_a)$ and $X=\operatorname{diag}(\xi_a)$.
For distinct nodes $x_i$ let $\ell_j^x(v)=
\prod_{k\ne j}(v-x_k)/(x_j-x_k)$ and set $D(x)_{ij}=(\ell_j^x)'(x_i)$.
This matrix differentiates a polynomial of degree $<N$ on its nodal
values.

\begin{proposition}\label{prop:tcm-top-particle}
On the locus of distinct nonzero position coordinates $\xi_i$, the top
Wronskian is the characteristic polynomial of the trigonometric
Calogero-Moser matrix in the interpolation frame:
\begin{equation}
 L_8=P-\epsilon\operatorname{diag}(\xi_i)D(\xi),\qquad
 \det M(z)/\Delta(\xi)=\det(zI-L_8).
 \label{eq:lower-eight}
\end{equation}
Thus $\det M=\Delta(\xi)\Lambda$ prescribes every coefficient of the
classical spectral level.
\end{proposition}
\begin{proof}
The $j$th column of $M$ has components $\xi_a^j(z-p_a+j\epsilon)$.
Since $x\partial_x x^j=jx^j$, the matrix of these columns is
$(zI-P+\epsilon X D(\xi))V$. Taking determinants gives the assertion.
This is the canonical presentation of \cite[Theorem 2.17]{Zoo}.
\end{proof}

Explicitly let $w_i=\prod_{k\ne i}(x_i-x_k)$. Then
$D_{ii}=\sum_{k\ne i}(x_i-x_k)^{-1}$ and
$D_{ij}=w_i/[(x_i-x_j)w_j]$ for $i\ne j$.
The sign of the derivative term follows directly from a positive
shift in $s_a(z+j\epsilon)$ and from the choice $\det(zI-L)$.
Transposed, conjugated and opposite-shift Lax gauges can be compared
through the pencil. For example, (2.39) of \cite{Zoo} prints a plus sign
in the off-diagonal interpolation term, whereas (2.40)--(2.44) give
the minus derivative in \eqref{eq:lower-eight} for this convention.
Changing that sign only in the off-diagonal entries does not preserve
the displayed Wronskian matrix identity. The trace is
$\sum_i p_i-\epsilon\binom N2$, since the Euler derivation on
polynomials has eigenvalues $0,\dots,N-1$.
There is a corresponding rank-one relation
\[
 (\epsilon X-[X,L_8])_{ij}=\epsilon x_i w_i/w_j,\qquad x_i=\xi_i .
\]
In logarithmic positions the diagonal correction is a closed momentum
shift with one-form
$-\epsilon\sum_i x_iD_{ii}\,d\log x_i=-\epsilon\,d\log\Delta(x)$.
The off-diagonal factors $w_i/w_j$ disappear after conjugation by the
diagonal matrix with entries $w_i$.

\par\smallskip\noindent\textbf{Two particles.}
Put $\Delta=\xi_2-\xi_1$. Then
\[
 \Lambda(z)=(z-p_1)(z-p_2)+
 \epsilon\frac{\xi_2(z-p_1)-\xi_1(z-p_2)}{\Delta}.
\]
At $p_1$ one finds
$\Lambda(p_1)/\Lambda(p_1-\epsilon)=\xi_1/\xi_2$, provided both values
are nonzero. In the two-particle sector this equation is both the
XXX root condition in the present orientation and the condition that
the missing affine row completes the prescribed quadratic. The leading
part of $\Lambda$ determines $p_2$ from the trace once $p_1$ is given.
The corresponding classical model has multiplicative positions
$\xi_i$ and additive momenta $p_i$.

\subsection{The rational differential limit to oval 9}
\label{sec:limit-8-9}
Take $\xi_i=1+bc_i$ and $\epsilon=bh$ with $c_i$ distinct and
$h,z,p_i$ fixed. In each row the first divided difference is
\[
 \frac{(1+bc_i)f(z+bh)-f(z)}{b}\longrightarrow
 (c_i+h\partial_z)f(z).
\]
The $j$th divided difference gives the $j$th jet of the same
operator on the affine generator $z-p_i$. On distinct nodes write
$\ell_j^c(v)=\prod_{k\ne j}(v-c_k)/(c_j-c_k)$. The identity
$\ell_j^\xi(1+bv)=\ell_j^c(v)$ gives
$bD(\xi)_{ij}=(\ell_j^c)'(c_i)$. Consequently
\[
 (L_8)_{ij}=p_i\delta_{ij}-h(1+bc_i)(\ell_j^c)'(c_i)
 \longrightarrow p_i\delta_{ij}-h(\ell_j^c)'(c_i).
\]
This is the rational CM matrix at oval~9. Its finite site polynomial
and its normalized proper Wronskians follow by taking determinants
in these same scaled coordinates.

\subsection{Quantum trigonometric Calogero-Moser and Laumon spaces}
\label{sec:quantum-8}
Set $E_i=X_i\partial_{X_i}$, $q_{\rm s}=e^\delta$ and
$t=e^{k\delta}$ in the monic Macdonald operator
\eqref{eq:qlow-macdonald}. In this scaling the coupling transformation
$t\mapsto q_{\rm s}/t$ of Lemma~\ref{lem:macdonald-coupling-reflection}
is $k\mapsto 1-k$. Hold the multiplicative particle positions
$X_i$ fixed. Since $T_i=e^{\delta E_i}$, the momentum translations become differential operators.
Let $[N]_t=1+t+\cdots+t^{N-1}=D_1(1)$. Subtracting the scalar and
the translation of the center of mass leaves the Sutherland operator
\begin{align}
 S_k&=\lim_{\delta\to0}
 \frac{2}{\delta^2}\left(D_1-[N]_t-\delta\sum_i E_i\right)
       -k(N-1)\sum_i E_i \notag\\
 &=\sum_i E_i^2+
 k\sum_{i<j}\frac{X_i+X_j}{X_i-X_j}(E_i-E_j).
 \label{eq:qlow-sutherland}
\end{align}
Indeed the linear term of the coefficient of $T_i$ is
$k\sum_{j\ne i}X_i/(X_i-X_j)$. Multiplying by the linear derivative
from the shift and pairing $(i,j)$ with $(j,i)$ gives the displayed
first-order interaction. The scalar subtraction removes the entire
contribution in which no shift is differentiated.

For a symmetric space with restricted root system $A_{N-1}$ and
common root multiplicity $2k$, the interaction term in $S_k$ comes
from the radial Jacobian. Olshanetsky and Perelomov identified the
commuting quantum integrals at these couplings with radial parts of
invariant differential operators \cite[Theorems~1 and~2]{HistOPRadial}.

For generic complex $k$, the monic Jack polynomials $P^{(1/k)}_\lambda$
form a joint eigenbasis for the commuting differential operators on
symmetric polynomials. In this normalization,
\[
 S_k P^{(1/k)}_\lambda=
 \sum_{i=1}^N\left(\lambda_i^2+k(N+1-2i)\lambda_i\right)
 P^{(1/k)}_\lambda .
\]
This follows by expanding the Macdonald eigenvalue
$\sum_i e^{\delta(\lambda_i+k(N-i))}$ and taking the limit of the
normalized eigenpolynomial \cite{QLowMac,QLowJack}. Write
$\rho_i=k(N+1-2i)/2$. With a positive spectral parameter $v$ the
Sekiguchi-Debiard generating operator has eigenvalue
\[
 \prod_{i=1}^N\big(v+\lambda_i+k(N-i)\big)
\]
on $P^{(1/k)}_\lambda$ \cite{NazarovSklyanin}. For the Jack
normalization see \cite[Ch.~VI, \S10]{MacdonaldBook}.
All coefficients are joint eigenvalues. The shift from $\lambda_i+\rho_i$
to $\lambda_i+k(N-i)$ is the same constant $k(N-1)/2$ in each factor.
At exceptional Jack parameters one must check regularity separately
for each partition.

For continuous spectral data take $X_i=e^{y_i}$ and positive roots
$\alpha=e_i-e_j$ for $i<j$. Use the complex bilinear form
$\langle u,v\rangle=\sum_i u_iv_i$. The Harish-Chandra normalization
of the commuting algebra assigns eigenvalue $p(u)$ to a symmetric
polynomial $p$. The quadratic operator in \eqref{eq:qlow-sutherland}
has eigenvalue $\langle u,u\rangle-\langle\rho,\rho\rangle$ on the
hypergeometric function of Section~\ref{sec:quantum-7}.
At $u=\lambda+\rho$ this recovers the displayed Jack eigenvalue.

In the chamber $\operatorname{Re}y_1>\cdots>\operatorname{Re}y_N$, let
$Q_+=\sum_{i=1}^{N-1}\mathbb Z_{\ge0}(e_i-e_{i+1})$. A branch with
leading exponent $u-\rho$ has the expansion
$e^{\langle u-\rho,y\rangle}\sum_{\gamma\in Q_+} A_\gamma
e^{-\langle\gamma,y\rangle}$. Set $A_0=1$ and $A_\gamma=0$ outside
$Q_+$. Expanding $\coth(v/2)=1+2\sum_{j\ge1}e^{-jv}$ in
\eqref{eq:qlow-sutherland} gives
\[
 \big(2\langle u,\gamma\rangle-\langle\gamma,\gamma\rangle\big) A_\gamma
 =2k\sum_{\alpha>0}\sum_{j\ge1}
   \langle u-\rho-\gamma+j\alpha,\alpha\rangle A_{\gamma-j\alpha}.
\]
There are finitely many terms at each root degree. The recursion fixes
the branch when the left coefficient is nonzero for each
$\gamma\in Q_+\setminus\{0\}$.

The Weyl-invariant combination of the chamber waves satisfies the rational Ruijsenaars difference equations
in $u$. This exchange of position and spectral variable accounts for
the labels $\DiamondYangian$ at oval~8 and \emph{dual} $\DiamondYangian$
at oval~7. Section~\ref{sec:oval7-yangian} describes the finite-rank
quotient of the affine Yangian that realizes the difference operators.
Analytic continuation from $y_i$ to angles gives the trigonometric
interaction. For example, with two particles and $v=y_1-y_2$,
the radial part at zero total momentum is
$2\partial_v^2+2k\coth(v/2)\partial_v$.
Conjugating by $(2\sinh(v/2))^k$ gives the relative Schr\"odinger
operator $2\partial_v^2-k(k-1)/(2\sinh^2(v/2))-k^2/2$.
The coefficient $k(k-1)$ keeps the ordering correction visible.

The chamber eigenfunction also has a construction in equivariant cohomology.
Let $\mathcal L_{d}$ be the ordinary Laumon space of based
quasiflags of subsheaves of $\mathcal O_{\mathbb P^1}^{\oplus N}$,
with successive ranks $1,\ldots,N-1$ and degrees
$-d_1,\ldots,-d_{N-1}$. In localized equivariant cohomology form the
series
\[
 Z(m;\mathbf z)=\sum_{d\ge0}\mathbf z^{d}
   \int_{\mathcal L_{d}} e_T(T\mathcal L_{d}
       \otimes\mathbb C_{m\varepsilon}).
\]
Here $\varepsilon$ is the source rotation weight. Each tangent Chern
root is shifted by $m\varepsilon$, and localization divides its fixed-point
contribution by the unshifted Euler class. Let $a$ denote the vector
of additive framing weights and put $\nu=a/\varepsilon$. Choose the
positive roots so that $e^{-\alpha_i(y)}=z_i$ for simple roots.
On the trace-zero Cartan subalgebra, normalize the inner product by
$(\alpha,\alpha)=2$ and let $\Delta_{\mathfrak h}$ be its Laplacian.
In these coordinates the Schr\"odinger operator is
\[
 L(m)=\Delta_{\mathfrak h}
      -2m(m+1)\sum_{\alpha>0}
       \frac{1}{(e^{\alpha(y)/2}-e^{-\alpha(y)/2})^2}.
\]

\begin{theorem}\label{thm:tcm-laumon-chamber}
For generic $\nu$ the series of equivariant integrals determines the
Schr\"odinger chamber wave function with leading term
$e^{\langle\nu,y\rangle}$ and energy $(\nu,\nu)$ via
\[
 Y_{\nu,m}(y)=e^{\langle\nu,y\rangle}
  \prod_{\alpha>0}(1-e^{-\alpha(y)})^{m+1}\, Z(m;\mathbf z),
 \qquad L(m)Y_{\nu,m}=(\nu,\nu)Y_{\nu,m}.
\]
\end{theorem}
This is \cite[Theorem 7.5 and Remark 7.7]{QLowNegut}. The identity
first holds for positive integral $m$ and extends coefficientwise by
rationality in the equivariant parameters and $m$. The potential has
multiplicity $m(m+1)=k(k-1)$ for $k=m+1$. To compare chambers put $Z_i=X_i/X_{i+1}$ as in the flag vertex and
let $w_0$ reverse the $N$ coordinates. The positive simple roots in
the Harish-Chandra expansion give $e^{-\alpha_i(y)}=Z_i^{-1}$.
Evaluate that expansion at $y'=w_0y$, in the chamber $|Z_i|<1$.
Then $z_i=e^{-\alpha_i(y')}=Z_{N-i}$ and the order of the simple-root
degrees is reversed. With $u'=w_0u$ its leading exponential becomes
\[
  e^{\langle u'-\rho,y'\rangle}=e^{\langle u-w_0\rho,y\rangle}.
\]
For the Schr\"odinger wave the same reversal sends
$(\nu,y)$ to $(w_0\nu,w_0y)$ and preserves $e^{\langle\nu,y\rangle}$.
Replacing multiplicative Euler factors by additive ones explains why
the cohomological series occurs in the differential problem. The
stationary equation here uses ordinary Laumon spaces. The affine Laumon
construction at oval~6 has its own modulus and differential equation.

\subsubsection{The complete-flag polynomial at integral cotangent weight}
The framing specialization in the Macdonald problem of oval~5 has
a different geometric counterpart when the cotangent weight varies.
Let $V_N(Z;\kappa)$ be the cohomological complete-flag vertex at the
identity fixed point, with unit insertion and source rotation equal
to one. Set the additive framing weights to zero \emph{after} summing
the localization terms of each multidegree. Here $\kappa$ denotes the
cotangent weight of this vertex. Put
\[
 \delta=(N-1,N-2,\ldots,0),\qquad
 G_N(X)=\prod_{i=1}^N X_i^{\,i-1}.
\]
For $m\ge1$ integral, Theorem~1.1 of \cite{CompleteFlagDwork} gives
\[
 V_N(Z;-m)\in\mathbb Z[Z_1,\ldots,Z_{N-1}],\qquad
 G_N(X)^m V_N(Z;-m)=P_{m\delta}^{(-1/m)}(X).
\]
This staircase Jack has a regular specialization even though the
parameter $-1/m$ is singular for the general Jack family. In the
vertex gauge the renormalized commuting operators annihilate $V_N$.
For $N=2$, writing $\theta=Z_1\partial_{Z_1}$, one obtains
\[
 V_2(Z_1;-m)=\sum_{j=0}^m\binom mj^{\!2}Z_1^j,\qquad
 \big[\theta^2-Z_1(\theta-m)^2\big]V_2=0 .
\]
Indeed successive coefficients have ratio $(m-j+1)^2/j^2$.

\input{sections/rep-lower-8}

%% file: sections/rep-lower-8.tex
\subsection{The trigonometric Cherednik algebra and bispectrality}
\label{low:8}
At oval~8 the multiplicative coordinates survive, while the second
torus is replaced by its infinitesimal generators. This gives the
other polynomial representation of the very same graded algebra
\eqref{low:graded}. Its differential-reflection operators arise in
Cherednik's relation between affine Hecke algebras and the
Knizhnik-Zamolodchikov equations \cite{LowCheDunkl}. Their
joint spectral theory is developed in
\cite{MirrorHO,LowOpdam,LowOpLectures}.

One can recognize the two polarizations without choosing a basis.
At oval~7 the coordinate $w_i$ acts by multiplication and $U_i$
contains a translation. Here $U_i$ acts by multiplication and
$w_i$ preserves each finite-dimensional space of ordinary
homogeneous polynomials of fixed degree. In particular the two
modules impose different finiteness conditions on the same
commutative subalgebra. For the role of weight decompositions and
periodic skew diagrams in type $A$ see \cite{LowSuzukiCyl}.

\subsubsection{The commuting differential generators}
Use $k=c/d$, $d\ne0$. On Laurent polynomials in $X$ let $U_i$
act by multiplication by $X_i$, and let $S_{ij}$ act by the
ordinary transposition $s_{ij}$. The action of the remaining
generators in \cite[\S4(ii)]{Oval7KN} is $w_i=-d\,\mathsf Z_i$, where
\begin{equation}
 \mathsf Z_i=E_i+k\sum_{j\ne i}
       \frac{X_i}{X_i-X_j}(1-s_{ij})+k\sum_{j<i}s_{ij},
 \qquad E_i=X_i\partial_{X_i}.
 \label{low:trig}
\end{equation}
Here $\mathsf Z_i$ is an operator, while $Z_i=X_i/X_{i+1}$ above is a chamber coordinate. The
commutativity of the $\mathsf Z_i$ and the group relations imply that
symmetric polynomials in $\mathsf Z$ act on symmetric functions.
The last sum in \eqref{low:trig} determines the ordering of the
spectral parameters.

One can see that ordering directly in the limit $5\to8$.
Keep $X$ fixed and take $Q=e^\delta$, $t=e^{k\delta}$.
With $w_0$ the permutation reversing all coordinates, the operators
of \eqref{low:Y} satisfy
\[
 w_0Y_{N+1-i}w_0=1+\delta \mathsf Z_i+O(\delta^2).
\]
Indeed $Y_N=\Omega\prod_{a=1}^{N-1}(t\mathsf T_a^{-1})$
in increasing order. Expand $t\mathsf T_a^{-1}=\mathsf T_a+1-t$
and move the zeroth-order permutations to the right. The shift
contributes $E_N$ and each factor contributes
$kX_N(1-s_{aN})/(X_N-X_a)$. This gives $\mathsf Z_1$ after reversal.
The linear term in $\mathsf T_iY_{i+1}\mathsf T_i=tY_i$
then gives the recursion $\mathsf Z_{i+1}=s_i \mathsf Z_i s_i+k s_i$.
In particular the spherical generators at the two mixed ovals
come from opposite limits of the same ordered family.

\subsubsection{The ordered Jack spectrum}
The differential action of \eqref{low:graded} is faithful for
$d\ne0$. Indeed, use the ordered basis of
Proposition~\ref{low:7-pbw} and differential order in the $X_i$.
The symbol of $w_i$ is $-dX_i\xi_i$ in cotangent coordinates
$(X,\xi)$. Move the permutation to the right of $X^\beta$
in an ordered monomial. For each permutation the top symbols are
then distinct Laurent monomials in $X$ and $X_i\xi_i$ up to
nonzero constants. The coefficients at the distinct permutations
are separated by prescribing finite jets at the points of a
generic orbit. Descending in differential order proves the claim,
and projection gives a faithful spherical action. The vector $1$
has $S_i1=1$ and $w_i1=-c(i-1)$. The Laurent multiplications generate
the whole module from this character of the finite graded Hecke
subalgebra on $S,w$.

\begin{proposition}\label{low:8-spectrum}
For generic $k$ there is a basis of simultaneous eigenvectors of the
$\mathsf Z_i$ indexed by $\mu\in\mathbb Z^N$ and triangular in the
Laurent monomials. The eigenvalues for the vector with leading
monomial $X^\mu$ are
\begin{equation}
 \mu_i+k\big(\#\{j:\mu_j<\mu_i\}
                 +\#\{j<i:\mu_j=\mu_i\}\big).
 \label{low:8-ordered}
\end{equation}
For the decreasing rearrangement $\lambda$ of $\mu$, the joint
eigenspace of the symmetric polynomials in $\mathsf Z$ has dimension
$|S_N\lambda|$ on Laurent polynomials. Its invariant line is spanned by the monic
Jack polynomial $P_\lambda^{(1/k)}$, allowing a common determinant
power.
\end{proposition}
\begin{proof}
On a monomial with $\mu_i>\mu_j$, the divided difference with
numerator $X_i$ in \eqref{low:trig} has coefficient one on the
original monomial. All other terms strictly decrease the squared
norm of the exponent vector. If $\mu_i<\mu_j$, the swapped
monomial occurs with coefficient $-1$, and again any interior
terms decrease the squared norm. The last sum in \eqref{low:trig}
cancels that swapped endpoint for $j<i$ and contributes the tie
term in \eqref{low:8-ordered}. All surviving swaps at unchanged
squared norm increase lexicographic order. This gives triangularity
on the finite set with fixed total degree and bounded squared norm.

For generic $k$ the ordered tuples are distinct, as is already seen
at $k=0$. A separating linear combination diagonalizes each finite
space, hence all the commuting operators there. The resulting
monic eigenvectors are compatible under inclusion. On an orbit of
exponents the unordered spectral tuple is
$\{\lambda_i+k(N-i):1\le i\le N\}$. Distinct orbits give distinct
tuples for generic $k$, as is again seen at $k=0$. Thus precisely
the eigenvectors indexed by the orbit contribute to its joint
eigenspace. On symmetric functions there is
one monomial sum for each orbit, so there is a unique monic joint
symmetric eigenvector with this leading term. The identification
with the Jack polynomial follows from the spherical Macdonald
limit in Section~\ref{sec:quantum-8}. Equivalently, the monic
triangular eigenvectors above are the nonsymmetric Jack polynomials
in the reversed order of \eqref{low:Y}.
\end{proof}

For two particles the matrices on the degree-one space with
basis $(X_1,X_2)$ are
\[
 \mathsf Z_1=\begin{pmatrix}1+k&-k\\0&0\end{pmatrix},\qquad
 \mathsf Z_2=\begin{pmatrix}0&k\\0&1+k\end{pmatrix}.
\]
The joint lines are spanned by $X_1$ and
$X_2+kX_1/(1+k)$ at $k\ne-1$. At generic $k$ their
symmetrizations span the same line generated by $X_1+X_2$.

\subsubsection{The centered radial Hamiltonian}
Put $\gamma=k(N-1)/2$. The centered operators have the restriction
\begin{equation}
 \left.\sum_i(\mathsf Z_i-\gamma)^2\right|_{\rm sym}
       =S_k+\langle\rho,\rho\rangle .
 \label{low:square}
\end{equation}
For a symmetric $f$ one has $\mathsf Z_i f=E_i f+k(i-1)f$. Applying
$\mathsf Z_i$ a second time and summing gives
\[
 \sum_i \mathsf Z_i^2 f
 =S_k f+k(N-1)\sum_i E_i f
       + k^2\sum_i(i-1)^2 f.
\]
Indeed each pair $i<j$ in the divided differences contributes
$k(X_i+X_j)(E_i-E_j)/(X_i-X_j)$, and the two first-order
contributions of the last sums distribute $k(E_i+E_j)$ over
the pair. Subtracting the center gives \eqref{low:square}.
For $N=2$ this adds $k^2/2$ to the radial Hamiltonian, precisely
the scalar in the relative Schr\"odinger gauge.
For the higher integrals, write $X_i=e^{y_i}$. Splitting off the
constant term of $X_i/(X_i-X_j)$ when $j<i$ gives
\[
 \mathsf Z_i-\gamma=\partial_{y_i}-\rho_i
  +k\sum_{j>i}\frac{1-s_{ij}}{1-e^{y_j-y_i}}
  -k\sum_{j<i}\frac{1-s_{ij}}{1-e^{y_i-y_j}},
\]
where the coefficients act on the left. These are the trigonometric
Dunkl operators for the positive roots $e_i-e_j$, $i<j$, in the
hypergeometric system \cite{MirrorHO,LowOpdam}. Thus the joint
character of $p(\mathsf Z-\gamma)$ is $p(u)$ in the Harish-Chandra
normalization. At the Jack lattice it is
$p(\lambda+\rho)$. Thus $\prod_i(v+\mathsf Z_i)$ recovers the
Sekiguchi-Debiard eigenvalue above.

\subsubsection{The two actions on one kernel}
Write $\rho_7$ for \eqref{low:demazure} and $\rho_8$ for
\eqref{low:trig}. The following normalization makes explicit the
order reversal when an operator passes through a kernel.
\begin{proposition}\label{low:kernel}
For $i'=N+1-i$ the assignments
\[
 \iota(U_i)=U_{i'},\qquad
 \iota(w_i)=-w_{i'}-d\gamma,\qquad
 \iota(S_i)=S_{N-i}
\]
extend by reversing products to an anti-involution of
$H_N^{\mathrm{gr}}$ preserving $e$. For every
$A\in eH_N^{\mathrm{gr}}e$ and the regular kernel of
Proposition~\ref{prop:rrs-hypergeometric-kernel},
\[
 \rho_7(A)_x\Phi(x,y)=\rho_8(\iota(A))_y\Phi(x,y),
 \qquad X_i=e^{y_i}.
\]
The identity holds as a meromorphic identity in the spectral
variables and on the common analytic domain in $y$.
\end{proposition}
\begin{proof}
In the off-diagonal relation \eqref{low:graded} reversing the
indices exchanges the minimum with the maximum. Moving the
transposition through $U$ restores the minimum. The two sums in
the diagonal relation are exchanged by the same calculation.
The scalar shift disappears in commutators, and the two adjacent
cross relations with $S_i$ are interchanged. This verifies the
anti-involution, which fixes the group average.

For a symmetric Laurent polynomial in $U$ the assertion follows
from \eqref{low:rrsrest} and the joint difference equations,
including the inverse full shift. For symmetric $p(w)$ it is the
Harish-Chandra equation, since $\rho_8(-w_i-d\gamma)=d(\mathsf Z_i-\gamma)$
has joint symmetric character $du=x$.

For completeness, these two subalgebras generate the spherical
algebra. Filter by degree in $w$, with $U_i^{\pm1}$ and the
permutations in degree zero. By the Poincar\'e-Birkhoff-Witt
theorem the associated graded spherical algebra is
\[
 \mathbb C[U_1^{\pm1},\ldots,U_N^{\pm1},w_1,\ldots,w_N]^{S_N}.
\]
The leading symbols of the commutators of $\sum_i w_i^{b+1}$
with $\sum_i U_i^a$ are
$-d a(b+1)\sum_i U_i^a w_i^b$ for $a\ne0$, $b\ge0$.
This follows by taking the principal differential symbols in
\eqref{low:trig}, or directly by cancellation of the permutation
terms in \eqref{low:graded}. Together with the pure power sums
these generate the invariant ring. Indeed multiplying sums over
one index gives sums over distinct indices after subtracting
terms with coincident indices, inductively. Lifting through the
filtration proves generation. Since the two actions use different
variables, passing a product through $\Phi$ reverses its order.
\end{proof}

The proposition concerns the spherical action on the analytic
kernel. It makes no choice of a measure for an integral transform.
The rational difference and trigonometric differential
representations are related here in every particle number before
taking any stable limit.

\subsubsection{Taylor expansion of the common wave}
There is a second comparison with the rational point of the diamond
that keeps the translation step $d$ finite. Take $k$ regular both for
the hypergeometric germ of Section~\ref{sec:quantum-7} and for the
rational Dunkl operators of Section~\ref{sec:quantum-9}. Denote by
$V$ the filtered isomorphism of Proposition~\ref{low:7-pairing}
acting on $w=x$. The following formula concerns Taylor coefficients
at a common origin, so no measure or choice of an integral contour
is needed.

\begin{proposition}\label{low:8-taylor}
The homogeneous Taylor coefficient of degree $m$ in $y$ of
$\Phi(w,y)$ is polynomial in $w$ of degree at most $m$. As a
formal series in $y$,
\begin{equation}
 V_w\Phi(w,y)=\Phi(0,y)\,
 J_k\left(w,\left(\frac{e^{y_i}-1}{d}\right)_{i=1}^N\right),
 \label{low:8-taylor-eq}
\end{equation}
where $J_k$ is the symmetric Dunkl kernel.
\end{proposition}
\begin{proof}
Write $\Phi_m$ for the degree $m$ part of the analytic germ.
In logarithmic coordinates the component of $\mathsf Z_i-\gamma$
that lowers Taylor degree by one is the rational Dunkl operator in
$y_i$, since
\[
 \frac{e^{y_i}}{e^{y_i}-e^{y_j}}
     =\frac{1}{y_i-y_j}+\frac12+O(y_i-y_j).
\]
Every other component preserves or raises degree. For homogeneous
symmetric $p$ of degree $m$, take the constant Taylor coefficient in
\[
 p(\mathsf Z-\gamma)\Phi=p(w/d)\Phi .
\]
The right side gives $p(w/d)$ since $\Phi_0=1$. On the left the
only contribution from $\Phi_m$ is
$(p(\mathcal D_y)\Phi_m)(0)$, and there is no contribution from
higher degrees. Induction on $m$ and the nondegenerate invariant
pairing of Lemma~\ref{low:9-pairing} give the polynomial bound.
In particular the difference equations extend across coincident
$w$ as identities on Taylor coefficients.

Apply $V$ coefficientwise and use
Proposition~\ref{low:7-pairing}. The elementary symmetric functions
of $1+d\mathcal D_w$ have character $e_r(e^y)$ on the result.
Translating and rescaling the polynomial generators gives character
$p((e^y-1)/d)$ for every symmetric $p(\mathcal D_w)$. At $w=0$ the
value is $\Phi(0,y)$, since all the coefficients are symmetric in
$w$. These data determine each homogeneous component in $w$ by
the same pairing. The right side of \eqref{low:8-taylor-eq} has
precisely these data by Theorem~\ref{thm:rcm-dunkl-kernel}.
\end{proof}

Symmetry in $w$ is essential to this uniqueness argument. At $y=0$
the ordered equations $e_r(U)f=\binom Nr f$ on the full polynomial
ring have the entire solution space of Corollary~\ref{low:7-harmonics}
before applying $V$. The comparison
uses the invariant line and applies $V$ to one polynomial at a time.
It requires no extension of $V$ to a space of analytic functions.

For $k=0$ the normalized wave is the permutation average of
$\exp(\langle w,y\rangle/d)$. The falling-factorial change of
basis from Section~\ref{low:7} takes it to the permutation average
of $\exp(\langle w,e^y-1\rangle/d)$. For general $k$ the scalar
$\Phi(0,y)$ records the difference between normalization at
$y=0$ and at $w=0$.

\subsubsection{The quadratic coefficient on the trace-zero slice}
The distinction between $V$ and its associated graded already
appears in the first nonconstant relative term. Take $\sum_i y_i=0$
and $N\ge2$. With $q$ as in~\eqref{low:7-quadratic}, one has
\begin{equation}\label{low:8-quadratic}
 \frac{\Phi(w,y)}{\Phi(0,y)}
 =1+\frac{q(w)q(y)}{2d^2(N-1)(1+Nk)}+O(\|y\|^3).
\end{equation}
To see the cancellation, put $\xi_i=(e^{y_i}-1)/d$ in
\eqref{low:9-quadratic}. To degree two one has
$\sum_i\xi_i=q(y)/(2d)$ and $q(\xi)=q(y)/d^2$.
By~\eqref{low:8-taylor-eq}, applying $V_w$ to the left side of
\eqref{low:8-quadratic} therefore gives a quadratic term
\[
 \frac{\bar w\,q(y)}{2d}
 +\frac{q(w)q(y)}{2d^2(N-1)(1+Nk)} .
\]
Its first summand is exactly the correction in
\eqref{low:7-quadratic} applied to the second. This recovers
translation invariance in the spectral labels on the trace-zero slice
through second order.

%% file: sections/oval-9-rational-cm.tex
\section[Rational Calogero-Moser]{Rational differential opers and rational Calogero-Moser}
\label{sec:oval9}
\subsection{Inverse-square particles, bispectrality and Gaudin eigenlines}
In 1971 Calogero solved the quantum many-body problem on the line with
inverse-square and quadratic interactions \cite{HistCal}. For the
unconfined classical system Moser used an isospectral matrix flow to
construct integrals and analyze scattering \cite{HistMoser}.
Olshanetsky and Perelomov obtained an explicit solution of the
generalized rational Calogero model from geodesic motion on flat
symmetric spaces \cite{HistOPFlat}. Dunkl constructed commuting
differential-reflection operators for finite reflection groups,
from which the type-$A$ quantum particle integrals can be recovered
\cite{QLowDunkl}. Wilson's description of the completed classical
Calogero-Moser spaces by the adelic Grassmannian made the bispectral
involution visible even across particle collisions \cite{HistWilson}.

In 1976 Gaudin's commuting spin Hamiltonians supplied an inhomogeneous
quantum magnet with rational kernels \cite{HistGaudin}. Feigin,
Frenkel and Reshetikhin obtained its Bethe vectors from the
representation theory of an affine algebra at critical level
\cite{HistFFR}. The resulting relation to opers on the projective
line expresses apparent-singularity conditions as equations on a
flag \cite{IntroFrenkel}. In the canonical rational chart of the
Zoo, the same flag determines both a Gaudin eigenline on the regular
Bethe locus and a point on a classical Calogero-Moser level
\cite{Zoo}.

\par\smallskip\noindent\textbf{Summary of the results.}
For the rational differential oper of \cite{Zoo}, cancellation of
apparent poles gives the rational Gaudin Bethe equations
(Proposition~\ref{prop:rcm-differential-qq}), and the top Wronskian
gives the Calogero-Moser characteristic polynomial for distinct twist
nodes (Proposition~\ref{prop:rcm-top-particle}).
Section~\ref{sec:lower-square-new} identifies the two paths from
oval~5 to this level in every rank. In the two-parameter chart all
normalized canonical mixed minors and the entire particle matrix
have the same limit through ovals~7 and~8. At a point where the
Jacobian of the level equations in the momenta is invertible, the
two paths give the same local branch of the fixed level. For the
quantized particles, the symmetrized Dunkl kernel gives a normalized
joint eigenfunction at regular multiplicity
(Theorem~\ref{thm:rcm-dunkl-kernel}).

The two limits~\eqref{low:twopaths} give the same ordered Dunkl
operators of the rational Cherednik algebra at $\hbar=1$ before
restriction to invariants. At regular multiplicity their elementary
symmetric functions have the $N!$-dimensional space of Dunkl
harmonics as common polynomial kernel
(Corollary~\ref{low:7-harmonics}). Its invariant part is the
constant line. Under the nondegenerate pairing of
Lemma~\ref{low:9-pairing} the symmetric Dunkl kernel represents
evaluation on invariants. It transfers the spherical action by the
anti-involution interchanging $x_i$ and $y_i$. The order-four
automorphism sends $(x_i,y_i)$ to $(y_i,-x_i)$
(Section~\ref{low:9}).

\subsection{The cyclic jets and the rational particle space}
\label{sec:lower-nine}
Take $\mathbb A^1$ with coordinate $z$ and fix a regular semisimple
$G=\operatorname{diag}(g_1,\ldots,g_N)$, $N\ge2$.

\begin{definition}
A \emph{differential oper} in this rational chart consists of a rank-$N$
bundle $E$ on $\mathbb P^1$, a meromorphic connection $\nabla$ and a
full flag $0=E_0\subset E_1\subset\cdots\subset E_N=E$. On the finite
regular locus $\nabla E_i\subset E_{i+1}\otimes\Omega^1$.
For $G_i=E_i/E_{i-1}$ the resulting $\mathcal O$-linear second
fundamental forms $G_i\to G_{i+1}\otimes\Omega^1$ are generically
invertible. Finite regular singularities of color $i$ and multiplicities
$\operatorname{ord}_a\Lambda_i$ mean that these maps extend across
the sites in the regular frame and have precisely the zero divisor
of the monic polynomial $\Lambda_i$. Isomorphisms carry the connection
and flag to one another.
\end{definition}

\begin{definition}
A \emph{Miura oper} carries a second full flag preserved by $\nabla$.
It is \emph{rationally $G$-twisted} if a meromorphic gauge brings the
connection to $d+G\,dz$. In the split frame we order the coordinate
lines to fix its Miura flag. For determinant one we take
$\sum_a g_a=0$ and the induced determinant connection to be trivial.
\end{definition}

In the coordinate $w=1/z$ the split connection has form $-G\,dw/w^2$.
Its eigenvalue differences specify the irregular type on the adjoint
bundle. On the affine plane its horizontal sections are
$e^{-g_a z}e_a$ in the coordinate basis. Let $s=(s_a)$ generate the
cyclic line, with no common finite zero of its components, and set $D_G=\partial_z+G$. The oper subbundle $E_i$
is the saturation of the span of $s,D_Gs,\ldots,D_G^{i-1}s$.
The order of a zero of the second fundamental form of color $j$
contributes $i-j$ times to the common divisor of the $i$-fold wedge.
Accordingly the $i$-row minors on this regular polynomial chart have
common site factor $F_i=\prod_{j<i}\Lambda_j^{i-j}$.

\subsection{Wronskians and the rational Gaudin equations}
\label{sec:rcm-gaudin-equations}
For a row set $I$ of size $i$, divide the determinant on those rows
of $s,D_Gs,\ldots,D_G^{i-1}s$ by $F_i$ and the Vandermonde
$\Delta_I=\prod_{a<b,\,a,b\in I}(g_b-g_a)$. Denote the results for
$I=\{1,\ldots,i\}$ and $\{1,\ldots,i-1,i+1\}$ by $Q_i$ and $U_i$,
respectively. Use monic site polynomials and fix the leading terms so
that $Q_0=Q_N=1$. Set $\delta_i=g_{i+1}-g_i$ and
$R_i=\Lambda_iQ_{i-1}Q_{i+1}$.

\begin{proposition}\label{prop:rcm-differential-qq}
The normalized differential Wronskians satisfy
\[
 Q_i U_i'-Q_i'U_i+\delta_i Q_iU_i=\delta_i R_i .
\]
Suppose each $Q_i$ has simple roots and $R_i$ is nonzero on these roots.
For fixed $Q_i,R_i$ the polynomial $U_i$ exists precisely when the
rational Gaudin equations hold at all roots of color $i$, and is then unique.
Writing $u_{ib}$ for the zeros of $Q_i$, $a_{ic}$ for the zeros of
$\Lambda_i$ with multiplicity, and $C_{ij}$ for the type-$A_{N-1}$
Cartan matrix, the equation at $u=u_{ib}$ reads
\[
 \delta_i+\sum_c\frac1{u-a_{ic}}
        -\sum_{(j,d)\ne(i,b)}\frac{C_{ij}}{u-u_{jd}}=0 .
\]
\end{proposition}
\begin{proof}
Use ordinary Wronskians of the quasi-polynomials $e^{g_a z}s_a(z)$.
Differentiating an initial string of columns differentiates only the
last one in its determinant, since each earlier term repeats a column.
The adjacent-minor identity gives the displayed formula after removing
the exponential factors and Vandermondes. The two remaining exponentials differ in exponent by $\delta_i$, and the
Vandermonde quotient on the right is $\delta_i$. The site factors give $F_{i+1}F_{i-1}/F_i^2=\Lambda_i$.
It follows that
\[
 \partial_z(e^{\delta_i z}U_i/Q_i)
    =\delta_i e^{\delta_i z}R_i/Q_i^2 .
\]
At a simple zero $u$ of $Q_i$ the residue vanishes precisely when
$\delta_i+R_i'(u)/R_i(u)-Q_i''(u)/Q_i'(u)=0$.
Expanding the logarithmic derivatives gives the stated Bethe equation.
Conversely choose the principal part of $U_i/Q_i$ at each $u$ to
match the double pole on the right. The residue condition matches
the accompanying simple pole. The resulting polynomial remainder is
inverted uniquely by $\partial_z+\delta_i$, which is triangular with
nonzero diagonal on each space of polynomials of bounded degree.
\end{proof}
On the nondegenerate locus with prescribed degrees and behavior at
infinity, the resulting polynomial system reconstructs the twisted
Miura oper \cite[Theorems 3.14--3.16]{Zoo}.

\subsection{The rational Calogero-Moser spectral level}
\label{sec:rcm-spectral-level}
\begin{proposition}\label{prop:rcm-top-particle}
For the canonical cyclic column $s_a=z-p_a$ and distinct twist nodes
$g_a$, the normalized top Wronskian is $\det(zI-L_9)$, where
$L_9=P-D(g)$, $P=\operatorname{diag}(p_i)$, and $D(g)$ differentiates
polynomials of degree less than $N$ on their values at the nodes.
Thus fixing the monic site polynomial $\Lambda(z)=\prod_{j=1}^N(z-a_j)$
fixes the entire rational Calogero-Moser spectral level.
\end{proposition}
\begin{proof}
For linear components $s_a=z-p_a$ one has
$(\partial_z+g_a)^j s_a=g_a^j(z-p_a)+jg_a^{j-1}$, including
the value at $g_a=0$ by polynomial continuation. Thus
\[
 M(z)=zV(g)-PV(g)+V'(g),\qquad
 L_9=P-D(g),\qquad D(g)=V'(g)V(g)^{-1},
\]
where $P=\operatorname{diag}(p_i)$, $V(g)_{aj}=g_a^j$ for
$0\le j<N$, and $V'(g)_{aj}=j g_a^{j-1}$ is the rowwise derivative.
Right multiplication by $V(g)^{-1}$ gives $M(z)V(g)^{-1}=zI-L_9$.
Taking determinants yields the characteristic-level presentation of
\cite[Theorem 3.20]{Zoo}.
\end{proof}
In ovals $5,7,8,9$, $P$ records the roots of the affine row
components. In the CM corners the diagonal entries of the Lax matrix
incorporate the displayed position-dependent momentum shift.
For $X=\operatorname{diag}(g_i)$ and $w_i=\prod_{k\ne i}(g_i-g_k)$,
$[X,L_9]_{ij}=-w_i/w_j$ off the diagonal, and its diagonal vanishes.
Thus $I-[X,L_9]$ has rank one in this coupling convention. This
recovers the rational CM rank condition in addition to the
characteristic polynomial. An affine change of coupling or a
conjugation changes the customary matrix representative.

\par\smallskip\noindent\textbf{Two particles and the discriminant.}
For $\delta=g_2-g_1$ one finds
\[
 \Lambda(z)=(z-p_1)(z-p_2)+(p_2-p_1)/\delta .
\]
Hence $\Lambda'(p_1)/\Lambda(p_1)=-\delta$ on the admissible locus.
If the sites are $a_1,a_2$ and $A=a_1+a_2$, $B=a_1a_2$, then
$p_2=A-p_1$ and
\[
 p_1^2-(A-2/\delta)p_1+B-A/\delta=0 .
\]
The discriminant is $(a_1-a_2)^2+4/\delta^2$. This is a regular
two-sheeted fixed-position fiber away from its branch locus, with the
usual exclusions at inadmissible roots. Its branch and the ordered
Miura marking illustrate why a scheme-level degeneration needs more
than an equality of characteristic polynomials.
\subsection{Recovering the other polarization}
\label{amsframe:lower-mirror}
The four polynomial Wronskians admit a common interpretation of their
spectral parameters. Fixing the twists amounts to diagonalizing the
position matrix $X$. Fixing the zeros of the top Wronskian gives the
eigenvalues of $L$. If both spectra are simple, diagonalizing $L$
instead gives a second ordered flag and a second set of particle
coordinates. The rank-one equations determine the matrix in this
second frame, including the sign or inversion of a parameter under
exchange. This is the matrix description of the bispectral
correspondence in \cite[\S4]{Zoo}.

For tRS take the relation $XL-qLX=uv^{\mathsf T}$. The pair
$(X',L')=(L,X)$ satisfies the same equation with $q'=q^{-1}$,
since $LX-q^{-1}XL=-q^{-1}uv^{\mathsf T}$. In a basis where
$X'=\operatorname{diag}(a_i)$ one has
\[
 L'_{ij}=\frac{u'_iv'_j}{a_i-q^{-1}a_j}.
\]
Assume that these denominators and the components of the rank-one
factors are nonzero. Residual diagonal conjugation fixes the relative
column factors, yielding the interpolation matrix of the tRS section
at twist $a$ and shift $q^{-1}$. In particular its affine-row momenta
are $p'_i=L'_{ii}/\ell_i^a(qa_i)$, where $\ell_i^a$ is the cardinal
polynomial at node $a_i$. Its prescribed site polynomial is now
$\det(zI-X)$. The exchange thus has a meaning for both sets of
coordinates of the oper.

The same argument relates two different models on the mixed edge.
In the rRS frame write $G$ for the additive position matrix and $M$
for the invertible Ruijsenaars matrix at coupling $h$. Its rank-one
condition is $[G,M]-hM=uv^{\mathsf T}$. The pair $(X',L')=(M,-G)$
satisfies
\[
 hX'-[X',L']=-uv^{\mathsf T},
\]
the tCM condition with additive step $h$ in the conventions of this
paper. If $a_i$ are the distinct eigenvalues of $M$ and $\Pi_i$ its
spectral projectors, the diagonal entries of $L'$ in the $M$-eigenbasis
are $-\operatorname{tr}(\Pi_i G)$. Recover the affine-row momenta by
adding $h a_i\sum_{j\ne i}(a_i-a_j)^{-1}$ to these entries.
The off-diagonal entries follow from the rank-one equation after
diagonal conjugation. Consequently the tCM site polynomial has
roots equal to the negatives of the original rRS position
eigenvalues. Keeping $L'=G$ instead reverses the sign of the step.

At the rational oval the relation $I-[G,L]=uv^{\mathsf T}$ is
invariant under $(G,L)\mapsto(L,-G)$. Its matrix symplectic form
$\operatorname{tr}(dL\wedge dG)$ is invariant as well. For ordered
eigenvalues $a_i$ of $L$, the spectral projectors and the dual
affine-row momenta have the explicit expressions
\[
 \Pi_i=\prod_{j\ne i}\frac{L-a_jI}{a_i-a_j},\qquad
 p'_i=-\operatorname{tr}(\Pi_iG)
                   +\sum_{j\ne i}\frac1{a_i-a_j}.
\]
Indeed the diagonal of the transformed Lax matrix is the first term,
and the second term undoes its interpolation shift. The diagonal
entries of the transformed rank-one matrix are all one. Its
off-diagonal entries therefore fix the remaining Lax entries uniquely
up to a diagonal change of basis. This reconstructs both the dual
linear components $z-p'_i$ and their Wronskians.

For two centered particles choose a diagonal gauge with
\[
 G=\begin{pmatrix}g&0\\0&-g\end{pmatrix},\qquad
 L=\begin{pmatrix}b&-1/(2g)\\1/(2g)&-b\end{pmatrix},\qquad
 a^2=b^2-\frac1{4g^2}.
\]
Here $b$ is the diagonal entry in the Lax gauge. For $ga\ne0$,
$\Pi_+=(I+L/a)/2$ and the first diagonal entry of the dual matrix
is $b'=-gb/a$. Its squared eigenvalue is
$(b')^2-1/(4a^2)=g^2$, as required by the exchange. The full
transformation remembers the ordered eigenline and hence the sign of
$a$ on a local sheet. The equation in $a^2$ alone forgets that
ordering.

Before taking the quotient by permutations, a second application of
the rational exchange gives $(-G,-L)$. This is the simultaneous
sign in the additive positions and momenta. It explains the reflected
site polynomial in the mixed calculation and fixes the orientation of
the rational endpoint when the two routes through the lower face are
compared. At a repeated eigenvalue the projector formula has a pole.
There the conjugacy class and its invariant subspaces supply data which
are invisible in a list of characteristic roots.
\subsection{The incoming limits from ovals 7 and 8}
\label{sec:lower-square-new}
This calculation controls all canonical mixed minors and all the
coefficients of the classical characteristic, in general rank.
Take distinct $c_i$, affine momenta $P_i$, coupling $h\ne0$, transformed
spectral coordinate $u$, and two deformation parameters $a,b$. Put
\[
 \xi_i=1+bc_i,\qquad p_i=1+a P_i,\qquad z=1+au,\qquad q=1+abh .
\]
The fixed sites in this chart are $1+a A_j$. A common scalar rescales
the twist into $\mathrm{SL}(N)$ if desired. The scalar cancels from all the
normalized minors. The following identities extend to the axes, where
the original Vandermonde or site coordinates may coalesce.

\subsubsection{All mixed minors}
Under the indicated change of variables the shift is
$u\mapsto u+bh(1+au)$. On the affine row space in $u$, the operator
$(\xi_i T-1)/b$ acts exactly by
\[
 \mathcal D_i=c_i+h(1+bc_i)(1+au)\partial_u .
\]
There is no Taylor remainder for an affine component, and iteration
stays in the affine space. Replace consecutive columns
$(\xi_i T)^j$ by $(\xi_i T-1)^j$, $j=0,\ldots,k-1$. This triangular
column change has determinant one. Dividing by the Vandermonde
normalization therefore gives, for \emph{every} $k$-element row set $I$,
\begin{equation}
 \frac{\det M_I(1+au)}{a^k\Delta_I(q\xi)}
  =q^{-\binom{k}{2}}
    \frac{\det[(\mathcal D_i)^j(u-P_i)]_{i\in I,\,0\le j<k}}
         {\Delta_I(c)} .
 \label{eq:lower-whole-square}
\end{equation}
The right side is holomorphic near $(a,b)=(0,0)$. On $b=0$ the jets
are $c_i+h(1+au)\partial_u$; in $z=1+au$ these are
$c_i+ah z\partial_z$, the oval-7 jets. On $a=0$ the entries are
binomial differences of the oval-8 additive shift of size $bh$
with twist $1+bc_i$. At the origin the jets are $c_i+h\partial_u$
at oval 9. The same minor is reached on both paths, including its
normalization, for proper and top minors. On a chart where the
limiting proper minors keep their rank this also transports the
associated flag subspaces in the transformed spectral coordinate.
If the residual roots stay simple, away from the indicated poles
and adjacent diagonals, the scalar Bethe relations specialize as
identities and the roots continue locally whenever their coefficient
family does. Continuation of individual solutions of a fixed level
uses the additional Jacobian condition below.

\subsubsection{Every coefficient of the classical level}
The Lagrange polynomials at the nodes $c_i$ give a single family of
normalized Lax matrices,
\begin{equation}
 \mathcal L_{ij}(a,b)=
 \frac{(1+aP_i)\ell_j^c\bigl((c_i-ah)/(1+abh)\bigr)-\delta_{ij}}{a}.
 \label{eq:lower-classical-square}
\end{equation}
Indeed $1+b(c_i-ah)/(1+abh)=\xi_i/q$. Affine covariance of
interpolation identifies $I+a\mathcal L$ with $L_5$. Its apparent
pole at $a=0$ is removable since $\ell_j^c(c_i)=\delta_{ij}$. The
limits along the two axes are
\begin{align*}
 I+a\mathcal L(a,0)&=
 [\,(1+aP_i)\ell_j^c(c_i-ah)\,]_{ij},\\
 \mathcal L(0,b)_{ij}&=P_i\delta_{ij}
            -h(1+bc_i)(\ell_j^c)'(c_i),\\
 \mathcal L(0,0)_{ij}&=P_i\delta_{ij}-h(\ell_j^c)'(c_i).
\end{align*}
The first is the rational RS matrix at additive coupling $ah$. The
second is the trigonometric CM matrix in the nodes $\xi_i=1+bc_i$
at step $bh$, since $(\ell_j^c)'(c_i)=b(\ell_j^\xi)'(\xi_i)$.
The third is rational CM at coupling $h$. This proves the four
canonical arrows on the full normalized Lax pencil and the equality
of both composed paths. Taking determinants commutes with all these
specializations, hence every coefficient and every regular spectral
projector at a simple isolated eigenvalue has the same limit. Together
with \eqref{eq:lower-whole-square} it also identifies the chosen mixed
minors on each path.

Lastly fix $A_j$ and impose $\det(uI-\mathcal L)=\prod_j(u-A_j)$.
If the Jacobian of these $N$ coefficient equations in $(P_i)$ is
invertible at a common corner point, the implicit function theorem gives
a unique holomorphic branch of momenta on a bidisk and therefore actual
commuting limits on that local branch. Such points occur, for example
by perturbing distinct momenta at $h=0$, where the Jacobian is a
Vandermonde. The result concerns these regular canonical data. It does
not give a simultaneous compactification of all singular fibers or
transport an arbitrary folded boundary, a Hilbert-space norm or an
independently chosen Baxter operator.
\subsection{The quadratic Hamiltonian in particle coordinates}

On the regular type-$A$ loci of the Zoo the four lower ovals carry,
respectively, multiplicative difference opers (5), trigonometrically twisted
differential opers (7), additive difference opers (8), and rationally twisted
differential opers (9). Their magnetic quantum partners are XXZ,
trigonometric Gaudin, XXX, and rational Gaudin. On the canonical charts
with fixed twist and simple site polynomial $\Lambda(z)=\prod_a(z-a)$,
the classical presentation prescribes
$\det(z-L)=\Lambda(z)$ for the appropriate Lax matrix. The Wronskian
provides the characteristic polynomial, while the roots of its partial
minors give the Bethe presentation of the same localized algebra.
The classical presentations for these four ovals are given in
\cite[Theorems~2.12, 3.24, 2.17 and 3.20, respectively]{Zoo}.
The admissible Miura and Bethe charts require the separate nondegeneracy
conditions in that paper.

A single interpolation matrix exhibits the two difference ovals.
Write $V_{ij}=\xi_i^j$ with $0\le j<N$ and distinct twists $\xi_i$.
At oval~8 take $s_i(z)=z-p_i$ and form
$M_{ij}(z)=\xi_i^j(z+j\epsilon-p_i)$. Then $M(z)=zV+M(0)$, so
\[
 \frac{\det M(z)}{\det V}=\det(zI-L_8),\qquad
 L_8=-M(0)V^{-1}.
\]
This is the interpolation gauge of the tCM Lax matrix.
At oval~5 replace $z+j\epsilon$ by $q^jz$. Now the leading
matrix is $V_q=V\operatorname{diag}(q^j)$ and
$L_5=\operatorname{diag}(p_i)V V_q^{-1}$.
In both cases the top minor prescribes $\prod_a(z-a)$, with the
product taken over the sites $a$. The smaller adjacent minors encode
the polynomial $QQ$ equations. Evaluation at a simple root and its
inverse translate eliminates the complementary minor, giving XXZ for
the multiplicative shift and XXX for the additive shift. This explains
at the level of a matrix pencil why the site polynomial becomes the
classical characteristic polynomial.

At the two differential ovals let $C_{ij}$ be the type-$A$ Cartan
matrix, let $s_{ib}$ denote simple-root Bethe coordinates of color $i$,
and let $a_{ic}$ be the roots of the site polynomial at that color.
In the twist convention of \cite[Theorems 3.15 and 3.23]{Zoo}, their
equations differ by the twist term,
\[
 T_i(s_{ib})-\sum_{(j,d)\ne(i,b)}
        \frac{C_{ij}}{s_{ib}-s_{jd}}
    +\sum_c\frac{1}{s_{ib}-a_{ic}}=0,\qquad
 T_i(s)=
 \begin{cases}
 (\gamma_{i+1}-\gamma_i)/s & (7),\\
 \gamma_{i+1}-\gamma_i & (9).
 \end{cases}
\]
Thus the passage between these two presentations involves the marked
singularity at zero as well as the scaling of the twist.

In the difference cases,
taking successive minors of translates of an oper generator produces
discrete Wronskians. In a differential limit the corresponding columns
become successive derivatives. More explicitly, for an analytic column
$f(z)$ of $k$ components and a local additive shift $h$, elementary
column operations give
\[
 h^{-k(k-1)/2}\det(f(z),f(z+h),\ldots,f(z+(k-1)h))
 \longrightarrow\det(f,f',\ldots,f^{(k-1)}).
\]
Indeed one can replace column $j+1$ by the $j$th forward difference
without changing the determinant, and divide that column by $h^j$.
At a multiplicative shift $z\mapsto e^hz$ the derivative is $z\partial_z$.
For a twisted shift the same argument uses the covariant derivative in
a frame whose parallel transport has a first-order limit. This calculation
fixes the leading Wronskian normalization on a regular chart. It does not
control a family whose flag degenerates or whose normalized determinant
vanishes identically at the limit.

There is an equally explicit two-parameter check on the classical side.
For distinct complex $X_i$ set $X_{ij}=X_i-X_j$ and take the square-root
branch equal to one at $s=0$. In the symmetric gauge the first
trigonometric RS Hamiltonian, with rescaled coupling, reads
\[
 H(s,b)=\sum_i e^{s P_i}
 \prod_{j\ne i}\left(1-
 \frac{\sinh^2(bsg)}{\sinh^2(b X_{ij})}\right)^{1/2}.
\]
For $b$ away from the poles the coefficient of $s^2$ is
\[
 [s^2]H(s,b)=\tfrac12\sum_i P_i^2
       -g^2\sum_{i<j}\frac{b^2}{\sinh^2(b X_{ij})}.
\]
Each quotient in the product extends holomorphically to $b=0$ near
$s=0$, with value $(sg/X_{ij})^2$. Consequently
\[
 \lim_{b\to0}[s^2]H(s,b)
   =[s^2]H(s,0)
   =\tfrac12\sum_i P_i^2-g^2\sum_{i<j}X_{ij}^{-2}.
\]
This gives the quadratic Hamiltonian on both paths in the same complex coupling convention.

\subsection{Quantum rational Calogero-Moser and the Dunkl kernel}
\label{sec:quantum-9}
Both paths to oval~9 give the same differential operator on symmetric
functions. First put $c=kd$ in the rational Ruijsenaars Hamiltonian
of \eqref{eq:qlow-rrs}. Its first integral takes the constant value
$N$ on $1$. Indeed the coefficient sum is $N$ by the residues of
$\prod_j(z-x_j+c)/(z-x_j)$ at the simple poles and at infinity.
For smooth analytic functions away from collisions,
\begin{equation}
 \lim_{d\to0}\frac{2}{d^2}\left(R_1-N-d\sum_i\partial_{x_i}\right)
 =B_k:=\sum_i\partial_{x_i}^2+
 2k\sum_{i<j}\frac{\partial_{x_i}-\partial_{x_j}}{x_i-x_j}.
 \label{eq:qlow-bessel}
\end{equation}
Equivalently put $X_i=e^{b x_i}$ in \eqref{eq:qlow-sutherland}.
Then $E_i=b^{-1}\partial_{x_i}$ and
$b\coth(b(x_i-x_j)/2)\to 2/(x_i-x_j)$, whence
$b^2 S_k\to B_k$. The two routes thus agree including the first-order
term in radial gauge. For restricted root multiplicity $2k$ this
limit is the passage to the flat symmetric space in the radial
construction of Olshanetsky and Perelomov
\cite[Theorem~2]{HistOPRadial}. On a chamber let
$\Delta(x)=\prod_{i<j}(x_i-x_j)$ and choose a branch of its $k$th power.
The Schr\"odinger operator in the kinetic normalization $-1/2$ is
\[
 -\tfrac12\Delta^k B_k\Delta^{-k}
 =-\tfrac12\sum_i\partial_{x_i}^2+
    k(k-1)\sum_{i<j}\frac1{(x_i-x_j)^2}.
\]
This gives the unconfined rational Hamiltonian.

To obtain the other $N-1$ integrals, let $s_{ij}$ exchange two
arguments and introduce the commuting rational Dunkl operators
\[
 \mathcal D_i f(x)=\partial_{x_i}f(x)
      +k\sum_{j\ne i}\frac{f(x)-f(s_{ij}x)}{x_i-x_j}.
\]
For any symmetric polynomial $p$, $p(\mathcal D_1,\ldots,\mathcal D_N)$
preserves symmetric functions. For $p=\sum_i z_i^2$ the restriction
is $B_k$: even when $f$ is invariant the derivative
$\partial_{x_i}f$ in the second application of $\mathcal D_i$ is
permuted into $\partial_{x_j}f$.

Call a complex multiplicity $k$ regular if the only polynomials
annihilated by every $\mathcal D_i$ are constants. All nonnegative
real multiplicities are regular.

\begin{theorem}\label{thm:rcm-dunkl-kernel}
For regular $k$ and $\xi\in\mathbb C^N$ there is a unique normalized
analytic Dunkl kernel satisfying
$\mathcal D_i E_k(x,\xi)=\xi_i E_k(x,\xi)$, $E_k(0,\xi)=1$.
Its Weyl symmetrization is a joint eigenfunction
\[
 J_k(x,\xi)=\frac1{N!}\sum_{w\in S_N}E_k(x,w\xi),\qquad
 p(\mathcal D)J_k=p(\xi)J_k\quad (p\in\mathbb C[z_1,\ldots,z_N]^{S_N}).
\]
\end{theorem}
The degree-preserving intertwiner $V_k$ is characterized by $V_k1=1$
and $\mathcal D_i V_k=V_k\partial_{x_i}$. Applying it to the exponential
gives the homogeneous expansion
\[
 E_k(x,\xi)=\sum_{m\ge0}\frac{1}{m!}\,
               V_k\big(\langle x,\xi\rangle^m\big).
\]
Existence of the intertwiner and analyticity of the kernel at regular
multiplicity are given in \cite[Theorems~2.23 and 2.32]{RoslerSurvey}.
For the nonnegative real case see also \cite{QLowDunkl,QLowRosler}.
Weyl covariance and $p(w\xi)=p(\xi)$ prove the joint equation after
averaging. In particular the coefficients of
$\prod_i(v-\mathcal D_i)$ have joint spectral polynomial
$\prod_i(v-\xi_i)$. In radial gauge the quadratic eigenvalue is
$\sum_i\xi_i^2$. In the chosen chamber the Schr\"odinger wave
$\Delta(x)^kJ_k(x,\xi)$ has energy $-\frac12\sum_i\xi_i^2$.
Purely imaginary $\xi$ gives the oscillatory real-chamber convention.

\subsubsection{The symmetric kernel and its rational limit}
Write $C_\nu$ for the Jack polynomial of index $1/k$ normalized by
$\sum_{|\nu|=m}C_\nu(x)=(\sum_i x_i)^m$ in $N$ variables.
The type-$A$ Bessel formula \cite[(2.5)]{RoslerBessel} reads
\[
 J_k(x,\xi)=\sum_{m\ge0}\frac1{m!}
     \sum_{\substack{|\nu|=m\\\ell(\nu)\le N}}
       \frac{C_\nu(x)C_\nu(\xi)}{C_\nu(1^N)} .
\]
Each homogeneous part continues meromorphically in $k$ by rational
dependence of $V_k$ and of the Jack coefficients. At removable
singularities of the displayed normalizations one first sums the entire
degree and then takes the limit. The constant term is one and the
linear term is $(\sum_i x_i)(\sum_i\xi_i)/N$. The symmetry
$J_k(x,\xi)=J_k(\xi,x)$ holds term by term at generic $k$ and extends
to regular $k$.

Convergence of the normalized wave under rational degeneration has
a separate analytic justification. For real $k\ge0$, put
$\mathcal F_k(u,y)=\Phi(du,y)$ in the normalization of
Section~\ref{sec:quantum-7}. Then
\[
 \lim_{b\downarrow0}\mathcal F_k(\xi/b,bx)=J_k(x,\xi)
\]
locally uniformly in $(x,\xi)\in\mathbb C^N\times\mathbb C^N$.
On the trace-zero Cartan this follows by Weyl averaging
\cite[Proposition~2.2 and (2.19)]{RoslerVoitLimit}. The scalar center
factor is exactly $\exp((\sum_i x_i)(\sum_i\xi_i)/N)$ at every $b$.
This proves a limit of wave functions in addition to the two
operator limits in \eqref{eq:qlow-bessel}.

Each $\mathcal D_i$ lowers polynomial degree. Thus every homogeneous
symmetric integral of positive degree has eigenvalue zero on a
polynomial joint eigenstate. Applying this to the elementary
generators gives $\prod_i(v-\xi_i)=v^N$, hence $\xi=0$.
The normalized kernel at that character is $J_k(x,0)=1$.
The partitions $\nu$ above index homogeneous summands of one wave.
In the unconfined system they do not index polynomial eigenstates at
nonzero character.

For $N=2$, set $s=(x_1+x_2)/2$, $v=x_1-x_2$. The normalized regular
symmetric solution is
\[
 J_k(x,\xi)=e^{(\xi_1+\xi_2)s}
 {}_0F_1\!\left(;k+\tfrac12;
    \frac{(\xi_1-\xi_2)^2v^2}{16}\right).
\]
In fact the relative equation is
$f''+2kv^{-1}f'=(\xi_1-\xi_2)^2f/4$.
The series at $v=0$ has $f(0)=1$ and only even powers. This is also
the direct confluence of the two-particle equation in
Section~\ref{sec:quantum-7}: substitute $c=kd$ and
$y_1-y_2=d(\xi_1-\xi_2)$, subtract $2f(v)$ and divide
by $d^2$. The $d^2$ coefficient already detects the multiplicity
parameter at the collision divisor.

At integral couplings the quasi-invariant realization also admits
Baker-Akhiezer waves \cite[\S1]{FeiginJohnston}. In the radial
differential gauge $k=-m$, $m\in\mathbb Z_{\ge0}$, these have the form
$\mathcal P(x,\xi)e^{\langle x,\xi\rangle}$ with polynomial
$\mathcal P$. For example, with $N=2$, $k=-1$ and
$a=(\xi_1-\xi_2)/2$, the relative wave $f(v)=(1-av)e^{av}$ obeys
\[
 f''(v)-\frac2v f'(v)=a^2 f(v).
\]
For generic $a$ this wave is not even in $v$. It solves the radial
differential expression in the quasi-invariant sector and retains its
exponential at nonzero spectral character.

\input{sections/rep-lower-9}

%% file: sections/rep-lower-9.tex
\subsection{The rational Cherednik algebra and its spherical limit}
\label{low:9}
Both degenerations leading to \eqref{eq:qlow-bessel} take place
already on the nonsymmetric modules. The common algebra is the
rational Cherednik algebra, also called the doubly degenerate
double affine Hecke algebra. We keep the permutation representation
of $S_N$ on $\mathbb C^N$, including the fixed line
\cite{QLowDunkl,LowOpLectures,LowEG}.

\subsubsection{Generators and the two limits}
Take commuting $x_i$, commuting $y_i$ and $\mathbb C S_N$ acting by
simultaneous permutation of both lists. The mixed relations are
\begin{equation}
 [y_i,x_j]=
 \begin{cases}
 -k s_{ij}, & i\ne j,\\
 \hbar+k\displaystyle\sum_{\ell\ne i}s_{i\ell}, & i=j.
 \end{cases}
 \label{low:rat}
\end{equation}
Here $\hbar$ records the coefficient of the derivative. The
Poincar\'e-Birkhoff-Witt isomorphism identifies the vector space of
this algebra with
$\mathbb C[x]\otimes\mathbb C S_N\otimes\mathbb C[y]$.
At $\hbar=1$ the polynomial representation has $y_i=\mathcal D_i$.
Indeed the difference of $x_j$ and its transposition in the divided
difference gives precisely the last terms in \eqref{low:rat}.
The center of mass contributes a Weyl algebra since
$[\sum_i y_i,\sum_i x_i/N]=1$. For two particles the relative
generators, acting in $v=x_1-x_2$, satisfy
\[
 \frac{y_1-y_2}{2}=\partial_v+\frac{k}{v}(1-s_{12}),\qquad
 \left[\frac{y_1-y_2}{2},v\right]=1+2k s_{12}.
\]
On even functions the square of the first operator is
$\partial_v^2+2k v^{-1}\partial_v$.

\subsubsection{Faithfulness, the polynomial pairing and the joint character}
The PBW statement above is the type-$A$ case of
\cite[Theorem~1.3 and the following remark (i)]{LowEG}. In the particle representation one can
check it by differential order. The relations move all the $y$'s
to the right, and at $\hbar\ne0$ the assignments
\[
 y_i=\hbar\partial_{x_i}
       +k\sum_{j\ne i}(x_i-x_j)^{-1}(1-s_{ij})
\]
give commuting operators by the Dunkl theorem at multiplicity
$k/\hbar$ \cite{QLowDunkl}. Their leading symbols are $\hbar\xi_i$.
For each permutation these symbols distinguish the ordered
monomials of maximal differential order. Prescribing jets at the
distinct points of a generic orbit separates the permutations,
and descending in order proves faithfulness. In particular
$eHe$ acts faithfully on symmetric polynomials, with $H$ here
denoting the rational Cherednik algebra. The specialization
$\hbar=0$ in the PBW statement uses the algebraic theorem.

\begin{lemma}\label{low:9-pairing}
At $\hbar=1$ and regular rational multiplicity $k$, the bilinear
pairing on homogeneous polynomials of each degree,
\begin{equation}
 (p,f)_k=\left.p(\mathcal D)f\right|_{x=0},
 \label{low:9-form}
\end{equation}
is nondegenerate. Its restriction to the invariant polynomials is
nondegenerate as well. In the full polynomial representation
the constant line is the unique joint eigenline of the Dunkl
operators, and in the invariant subspace it is the unique joint
eigenline of the symmetric Hamiltonians.
\end{lemma}
\begin{proof}
If $f$ of degree $m>0$ lies in the right radical, each
$\mathcal D_i f$ lies in the radical in degree $m-1$, by testing
with the polynomials $x_i p$. In degree zero the pairing is
ordinary multiplication. Induction and regularity imply $f=0$.
The spaces have equal finite dimension, so the pairing is perfect.
Simultaneous permutation of the arguments preserves it. Against an
invariant $f$ one may therefore replace $p$ by its group average,
proving the assertion on invariants.

A homogeneous polynomial of positive degree in the $\mathcal D_i$
lowers polynomial degree, so its only possible eigenvalue is zero.
For a joint eigenvector, testing its highest homogeneous component
with all polynomials of that degree, or all invariant ones in the
spherical problem, forces that degree to be zero.
\end{proof}

If we retain the full polynomial ring and impose only the symmetric
Hamiltonians, the joint eigenspace is $\mathcal H_k$ of
Corollary~\ref{low:7-harmonics}, of dimension $N!$. For example,
at $N=2$ the relative coordinate $v$ belongs to this space even
though $(y_1-y_2)v/2=1+2k$. The isomorphism $V$ of
Proposition~\ref{low:7-pairing} carries the ordered difference
eigenspace onto $\mathcal H_k$ for every nonzero step $d$.

The same argument proves simplicity of the full polynomial module
at regular multiplicity. A nonzero vector of minimal degree in a
submodule is killed by all $\mathcal D_i$, hence is a constant.
Multiplication by the $x_i$ generates the rest. This argument uses
the stated regularity hypothesis. Already at $N=2$ the action on
$v^m$ of the relative generator above has coefficient
$m+k(1-(-1)^m)$ on $v^{m-1}$. It can vanish for an odd positive
$m$ at $k=-m/2$.

The pairing also describes the normalized solution of the
continuous spectral problem. If $J_{k,m}$ is the homogeneous term of
degree $m$ in $x$ of $J_k(x,\xi)$, then
\[
 (p,J_{k,m}(\,\cdot\,,\xi))_k=p(\xi)
 \qquad(p\text{ symmetric and homogeneous of degree }m).
\]
Apply the joint equations and evaluate at zero. Conversely these
conditions determine all the coefficients by
Lemma~\ref{low:9-pairing}. Thus the kernel represents evaluation
on the invariant polynomial ring. This is the property used
in Proposition~\ref{low:8-taylor}. Existence of the analytic
sum follows from Theorem~\ref{thm:rcm-dunkl-kernel}.

For example, let $\bar x=N^{-1}\sum_i x_i$ and
$q(x)=\sum_i(x_i-\bar x)^2$. Assume $N\ge2$ and regular $k$.
The two invariant quadratic polynomials are spanned by $q(x)$
and $(\sum_i x_i)^2$. Their pairing is diagonal. In fact,
\[
 \sum_i\mathcal D_i q=0,\qquad
 \sum_i\mathcal D_i^2 q=2(N-1)(1+Nk).
\]
The first derivative is $2(x_i-\bar x)$ in slot $i$ and the
second is $2(1-1/N+(N-1)k)$. Consequently
\begin{equation}\label{low:9-quadratic}
 J_k(x,\xi)=1+\bar x\sum_i\xi_i+
 \frac12\Big(\bar x\sum_i\xi_i\Big)^2+
 \frac{q(x)q(\xi)}{2(N-1)(1+Nk)}
 +O(\|x\|^3).
\end{equation}
This is the coefficient needed in the comparison with oval~8.

\subsubsection{Two paths to the same rational module}
At oval~8 put $X_i=e^{b x_i}$. In \eqref{low:trig} one has
$b E_i=\partial_{x_i}$ and
$b X_i/(X_i-X_j)\to 1/(x_i-x_j)$. At oval~7 set $w_i=x_i$
and $c=kd$ in \eqref{low:demazure}. These substitutions give
\begin{equation}
 b(\mathsf Z_i-\gamma)\longrightarrow\mathcal D_i,\qquad
 d^{-1}(U_i-1)\longrightarrow\mathcal D_i .
 \label{low:twopaths}
\end{equation}
For the second limit write $\pi=T_1^+s_1\cdots s_{N-1}$.
In $\pi S_{N-1}\cdots S_1$ the constant permutations cancel.
Differentiating the shift gives $\partial_{x_1}$. Selecting the
linear term of $S_a$ gives $k(1-s_{1,a+1})/(x_1-x_{a+1})$
after moving the permutations through it. This proves the claim
for $U_1$. Since $S_i^2=1$, the first derivative of
$U_{i+1}=S_iU_iS_i$ at $d=0$ is the conjugate of that of $U_i$
by $s_i$. Thus \eqref{low:twopaths} holds for every index.

For homogeneous symmetric $p$ of degree $m$ it follows that
\[
 \lim_{b\to0} b^m p(\mathsf Z-\gamma)
 =p(\mathcal D)=
 \lim_{d\to0}d^{-m}p(U-1).
\]
These are identities of operator coefficients on the regular locus,
with shifts expanded by Taylor's formula. Restricting to invariants
gives the whole commuting family. In particular the right side uses
polynomials in the $R_r$ of \eqref{low:rrsrest}, and the choice
$p=\sum_i y_i^2$ gives $B_k$ on either path.

There is also an exact localization relating ovals~8 and~9.
In the Laurent realization of oval~8 one has
\[
 x_i\longmapsto U_i,\qquad
 y_i\longmapsto U_i^{-1}
 \left(-\frac{w_i}{d}-k\sum_{j<i} S_{ij}\right).
\]
Indeed \eqref{low:trig} turns the second expression into the rational
Dunkl operator in $X_i$. Adjoining the inverse of $\prod_i x_i$
recovers the entire trigonometric algebra
\cite[Proposition~3.1]{LowSuzuki}, \cite[(4.4)]{Oval7KN}.
Here the variables are $X_i$ themselves, whereas
\eqref{low:twopaths} takes logarithmic coordinates near the identity.

\subsubsection{The kernel and the rotation}
At $\hbar=1$ let $e$ be the group average. Interchanging $x_i$
and $y_i$ and sending each permutation to its inverse defines an
anti-involution $\iota$ by \eqref{low:rat}. For regular $k$,
\[
 A_xJ_k(x,\xi)=\iota(A)_\xi J_k(x,\xi)
 \qquad (A\ \text{in the spherical algebra}).
\]
Indeed the kernel is symmetric in its two sets of arguments.
Theorem~\ref{thm:rcm-dunkl-kernel} proves the assertion on symmetric
polynomials in either set of generators. They generate the spherical
algebra by the argument of Proposition~\ref{low:kernel}. In this
case the leading symbol of
$[\sum_i y_i^{b+1},\sum_i x_i^{a+1}]$ is
$(a+1)(b+1)\sum_i x_i^a y_i^b$ for $a,b\ge0$ in the differential
order filtration.

The related order-four \emph{automorphism} fixes permutations and
sends $(x_i,y_i)$ to $(y_i,-x_i)$. The sign preserves the mixed
relations without reversing products. At $\hbar=0$ and $k\ne0$
the spherical algebra is commutative and identifies with the
coordinate ring of the Calogero-Moser space \cite{LowEG}. After
scaling to the unit rank-one relation, the rotation on the matrix
pair is $(G,L)\mapsto(L,-G)$. Thus the classical rotation and the
passage through the joint kernel use different signs for a reason.

\subsubsection{The polynomial module and the Hilbert scheme}
At $\hbar=1$ the vector $1$ is invariant under $S_N$ and is
killed by every $y_i$. Inducing this one-dimensional module from
$\mathbb C[y]\rtimes S_N$ gives $\mathbb C[x]$ by the ordered
basis theorem. Each $y_i$ lowers the degree by one. These are
the finiteness and local nilpotence conditions of the standard
module with trivial lowest weight in category $\mathcal O$.
On the complement of the reflection hyperplanes the Dunkl
operators give a flat connection, and its monodromy enters the
Knizhnik-Zamolodchikov functor of \cite{LowGGOR}. The spherical
projection retains the invariant polynomials used in the
particle problem.

The order filtration on the spherical algebra at $\hbar=1$
also gives a geometric comparison. Its associated graded ring is
$\mathbb C[x,\xi]^{S_N}$, the coordinate ring of
$\operatorname{Sym}^N(\mathbb C^2)$. The Hilbert-Chow map resolves
this quotient. Gordon and Stafford \cite{LowGS} use shifts of the
coupling to form a filtered $\mathbb Z$-algebra which, under their
parameter hypotheses, relates the spherical category to a
quantization of the Hilbert scheme. In the reflection representation
one removes the free center of mass. The commutative spherical
algebra at $\hbar=0$ discussed above instead describes the
Calogero-Moser deformation of the quotient.

\subsubsection{Double currents and particle number}
Deformed double current algebras in type $A$ arise in the study of
affine Yangians \cite{LowGuay}. For the rank-one current algebra the
construction of \cite[\S4]{LowEKR} uses spherical rational Cherednik
algebras in complex rank. To see the finite-particle operators entering
this construction, define the symmetrized moments by
\[
 \sum_{a+b=m} \frac{u^a v^b}{a!\,b!}T_{a,b}^{(N)}
 =\frac1{m!}\,e\sum_i (u x_i+v y_i)^m e .
\]
In particular $T_{0,0}^{(N)}=N e$, $T_{0,2}^{(N)}$ acts by $B_k$,
and the moments with $a=0$ generate the commuting Hamiltonians.
The associated graded moments for total degree are the polarized
power sums $\sum_i x_i^a y_i^b$. In complex rank the particle
number becomes a parameter. At fixed $N$ the power sums satisfy
relations already in the associated graded ring, for instance
Newton's identities express $\sum_i y_i^{N+1}$ in the first $N$
power sums. This distinguishes the stable current algebra from
its realization on the $N$-particle space.

%% file: sections/mirror-bispectral.tex
\section{Three-dimensional mirror symmetry and bispectral duality}
\label{sec:mirror-bispectral}

The reflection in Figure~\ref{fig:mirror-diamond} takes a system with
elliptic positions and multiplicative momenta to one with multiplicative
positions and elliptic momenta. What would identify the two systems?
At the classical level one asks for a canonical map that takes the
position functions in one polarization to a complete family of commuting
Hamiltonians in the other. Prescribing positions then corresponds to
prescribing a Hamiltonian level. Ruijsenaars realized this exchange by
constructing action-angle maps for Calogero-Moser systems and their
relativistic generalizations \cite{MirrorRuijI,HistRuijIII}. For the quantum particles the question
is whether one wavefunction solves the spectral equations in each of
its two sets of arguments, with eigenvalues given by functions of the
other set. This is the bispectral problem of Duistermaat and
Gr\"unbaum \cite{MirrorDG}, here allowing difference as well as
differential operators. On the spin side the corresponding assertion
identifies joint eigenvalues, or Bethe algebras on specified weight
spaces, as sites and twists exchange roles. The three statements
require different data. In particular the quantum/classical
correspondence within a single oval identifies a spin spectrum with a
classical particle fiber. It does not by itself produce a common
eigenfunction for the quantizations of two reflected particle systems.

\par\smallskip\noindent\textbf{Summary of the results.}
The elliptic reflections lead to two different questions.
Which operators correspond under a change of representation?
When does the same scalar wave solve both spectral problems?
Table~\ref{tab:elliptic-mirror} summarizes the answers for the
elliptic ovals. For comparison, Sections~\ref{sec:mirror-trigonometric-self}--\ref{sec:mirror-rational-self}
recall Macdonald evaluation symmetry at oval~5, the Heckman-Opdam
kernel shared by ovals~7 and~8, and the symmetry of the rational
Dunkl kernel at oval~9.

\par\smallskip\noindent\emph{Elliptic Ruijsenaars and its dual.}
On the marked chart, Wronskian residues recover all the electric
Hamiltonians (Proposition~\ref{prop:mirror-ers-electric-levels}).
At $t=Q$ the two quantum systems have a common wave in every rank
(Proposition~\ref{prop:mirror-ers-schur}). At generic $Q,t$ and formal
nonzero $\omega$ the situation changes. For $N\ge2$ a series in
$x_{j+1}/x_j$ with the prescribed single leading character cannot
satisfy both the KS pencil and the first ordinary eRS equation with
eigenvalue depending only on $x$
(Corollary~\ref{cor:ers-ordinary-chamber-rank}).

The two families arise as limits of the same spherical current
(Theorem~\ref{thm:dell-hall-current}). To compare their representations,
identify the surviving elliptic parameters and write $\omega$ for
their common value. The evaluation pairing of Theorem~\ref{rep:pairing}
reverses products. The formal Miki rotation $\mathcal S_\omega$
preserves products and has order four. In every rank its intertwiner
acts by
\[
 \mathcal U_N P_\mu^\omega=\frac{P_\mu^0(X)}{J_\mu G(X)},\qquad
 \mathcal U_N\rho_{2,\omega}(a)=
 \rho_{3,\omega}(\mathcal S_\omega a)\mathcal U_N
\]
(Theorems~\ref{rp:miki:universal} and~\ref{rp:miki:inter}).
The normalized KS current becomes a conjugated theta product in
the trigonometric Cherednik operators~\eqref{rp:miki:rotateks}.

What recovers the ordinary elliptic Hamiltonians? At level $(0,0)$
the linear correction $\mathcal E$ of~\eqref{rp:miki:E} gives
a commuting family independent of the particle number,
\[
 A_r=\mathcal E(\mathcal S_\omega e_r),\qquad
 \rho_{3,\omega}(A_r)=\mathsf D_r(\omega)\quad(1\le r\le N)
 \qquad\text{(Theorem~\ref{rp:miki:ers}).}
\]
The sharp rank bound in Lemma~\ref{rp:miki:sep} lets us test
commutativity coefficientwise in the particle representations.
Theorem~\ref{rp:miki:obs} explains why the correction matters.
For generic $Q,t$ and $N\ge2$, no continuous
$\mathbb C(Q,t)[[\omega]]$-algebra automorphism at level $(0,0)$
reducing to $\mathcal S_0$ sends even the first normalized KS mode
into the completed ordinary Hamiltonian algebra in the polynomial
representation.

\par\smallskip\noindent\emph{Geometry of the correction.}
On $T^*\operatorname{Gr}(r,N)$ the square of the correction factor
at a fixed point $I$ is the ratio $C_I^2=Z_I^\omega/Z_I^0$
of elliptic genus contributions. We obtain the factor from
complementary stable-envelope restrictions and choose the square
root with constant term one (Proposition~\ref{rp:correction:stab}
and Theorem~\ref{rp:correction:genus}). Theorems~\ref{rp:sheaves:transform}
and~\ref{rp:sheaves:laumon} realize the intertwiner by two integrals
on the same finite Laumon spaces. Inserting one multiplicative
class changes $P_\mu^\omega$ into $P_\mu^0$. The factors $J_\mu$
and $G(X)$ then give the normalization above.

\par\smallskip\noindent\emph{Elliptic Calogero-Moser and its dual.}
Even for two particles the electric energy varies at fixed
$A$-cycle exponent. The dual joint wave of Theorem~\ref{thm:oval-four-joint-wave}
has $N-1$ independent relative energies. After scalar conjugation in
the labels it satisfies the quadratic eCM heat equation
(Theorem~\ref{thm:mirror-ecm-heat}). For $N\ge2$, $h>0$,
$g/h>0$ and $g/h\ne1$, fix a bound on the span of the strictly
ordered real labels and take $|\omega|$ sufficiently small and
nonzero. No scalar conjugation on an open subset of this chamber
makes the equation stationary
(Corollary~\ref{cor:mirror-ecm-stationary-rank}).
On the multiplicative cover the same kernel intertwines the
corrected coordinate operators at oval~4 with all the elliptic
integrals at oval~6, order by order in $\omega$
(Theorem~\ref{rep:46-transfer}).

For the ordered transform, Theorem~\ref{rep:46-jet-integral} identifies
finite jets with polynomial rows in the initial frame, coefficientwise
in $\omega$. The Wronskian of Proposition~\ref{rep:46-scalar-wronskian}
controls the first-period continuations. The second position period
shifts the spectral labels of the scalar component.
Equation~\eqref{eq:cm-turn-normalization} specifies the change of frame.
We compare this continuation with the Poincar\'e biextension on the
scheme of orderings. For generic marks and $N\ge2$, degree-$N$ theta
products span every ordering fiber. Any fixed choice of $N!$ products
independent somewhere on an Abel fiber has a determinant divisor
of degree $N\,N!/2$ there (Propositions~\ref{rep:46-sharp-degree}
and~\ref{rep:46-frame-divisor}). For $N=3$ this degree is nine,
whereas the irreducible collision curve has degree six. Thus the
chosen products become dependent even at some triples of distinct points.

\par\smallskip\noindent\emph{The double-elliptic apex.}
The two degenerations exchange the degree of the spectral cover
and the length of each framing. The reduced Picard quotients on
the regular nodal locus cannot be identified by a fiberwise
birational map (Corollary~\ref{cor:par-nobir}). Coordinate-momentum
exchange is known for the relative two-body family. Its extension
to the marked KS system in higher rank remains open.

\par\smallskip\noindent\emph{Global and tensor product questions.}
Theorem~\ref{rp:mukai:stage} realizes the Ruijsenaars kernel on finite
Springer stages. For the meromorphic algebras generated by finite
words, charge conjugation has no automorphism square root
(Theorems~\ref{rp:toroidal:rigid} and~\ref{rp:toroidal:barethm}).
Adding moment maps for the second grading restores an order-four
action on a formal chart (Theorem~\ref{rp:toroidal:positive}).
The Picard pairing on the projective line exchanges the lattice
index and the scalar weight of the framing in the Springer kernel
(Theorem~\ref{rep:framed-kernel}). Charge conjugation reverses the
ordered meromorphic coproduct. A shifted twist gives a second
derivation of the correction (Theorem~\ref{rp:correction:twist}).
For the completed modes at level $(0,0)$ the quarter-turn changes
the coproduct by an explicit two-cocycle (Theorem~\ref{rep:co-miki}).
The row intertwiner has a meromorphic symbol on the multiplicative
cover. In every rank $N\ge2$ its simple-root coefficients obstruct
descent with common scalar automorphy (Corollary~\ref{rep:co-cover}).

\begin{table}[!htbp]
\caption{The elliptic reflections for the particle Hamiltonians
and markings of this paper.}
\label{tab:elliptic-mirror}
\centering\small
\begin{tabularx}{\linewidth}{@{}l >{\raggedright\arraybackslash}X >{\raggedright\arraybackslash}X@{}}
\toprule
Ovals & What is known & What remains to be identified \\
\midrule
\hyperref[sec:mirror-elliptic-rs]{\shortstack[l]{$2\leftrightarrow3$\\ {\scriptsize\S\,\ref*{sec:mirror-elliptic-rs}}}}
 & All electric levels are residues of Wronskian ratios on the marked
   chart. At $t=Q=q_{\rm s}$ there is a common wave in every rank.
   The formal rotation intertwines the toroidal modules and changes
   the coproduct by~\eqref{rep:co-T} at level $(0,0)$.
   The correction of Theorem~\ref{rp:miki:ers} recovers the ordinary
   Hamiltonians. Theorem~\ref{rp:miki:obs} rules out a direct exchange
   by a continuous lift of $\mathcal S_0$ at generic coupling for $N\ge2$.
 & A scalar common wave at generic coupling would need different
   asymptotics. The chamber expansion with one leading character
   fails for every $N\ge2$. Descent of the extended rotation and
   analytic boundary conditions remain open. \\
\addlinespace
\hyperref[sec:mirror-elliptic-cm]{\shortstack[l]{$4\leftrightarrow6$\\ {\scriptsize\S\,\ref*{sec:mirror-elliptic-cm}}}}
 & The two-body eCM admits a classical dual in action coordinates.
   At oval~4, Theorem~\ref{thm:zotov-oval4} proves classical involution
   and Corollary~\ref{cor:dual-cm-ordered} proves commutativity of the
   normalized quantum modes. Theorem~\ref{thm:oval-four-joint-wave}
   gives their joint wave for positive $h,g/h$ and $|\omega|$
   sufficiently small for the given label span.
   The corrected coordinates transfer to all eCM integrals
   by~\eqref{rep:46-paired}. The ordered sheaves are opposite
   (Theorem~\ref{rep:46-sheaf}). We continue the reflected germs
   with the scalar label shifts and transport the marked exchanges
   (Theorem~\ref{thm:cm-ordered-periods} and
   Proposition~\ref{prop:cm-period-exchange}).
 & Recover the electric level from the marks and determine whether
   the continued kernel descends with prescribed boundary conditions.
   The compact line has a meromorphic obstruction
   (Proposition~\ref{rep:46-compact-obstruction}). A scalar gauge
   cannot remove the heat term in the interacting chamber
   (Corollary~\ref{cor:mirror-ecm-stationary-rank}). \\
\addlinespace
\hyperref[sec:mirror-apex]{\shortstack[l]{$1\leftrightarrow1$\\ {\scriptsize\S\,\ref*{sec:mirror-apex}}}}
 & The relative two-body DELL family admits coordinate-momentum exchange.
   The marked modification recovers both Ruijsenaars limits on
   regular charts (Section~\ref{sec:surface-mirror}).
 & Relate the marked KS system to the proposed self-dual family.
   Identify the proposed spin dual and its two Ruijsenaars limits. \\
\bottomrule
\end{tabularx}
\end{table}

\subsection{The geometric meaning of the reflection}
\label{sec:mirror-geometry}
Three-dimensional mirror symmetry was introduced by Intriligator and
Seiberg as an exchange of Higgs and Coulomb branches
\cite{MirrorIS}. The brane construction of Hanany and Witten and the
duality of boundary conditions studied by Gaiotto and Witten give the
exchange of flavor masses and Fayet-Iliopoulos parameters a geometric
origin \cite{IntroHW,IntroGWBoundary,IntroGW}. For three-dimensional type-$A$ linear
quiver theories compactified on a circle, Gaiotto and the author identified the two parameter
sets with the sites and twists of the XXZ equations and with the two
spectra on a trigonometric Ruijsenaars level \cite{IntroGK}. For the
full flag one can see the identification in the oper itself. Fixing
the zeros of the top Wronskian fixes one unordered spectrum. Fixing
the diagonal twist fixes the other. The proper Wronskians record the
relative positions of the flags in the chosen presentation
\cite{IntroKSZ,IntroKZMirror,Zoo}. To transport an individual Bethe
solution one must also say how the two flags and their markings change.

There is an enumerative test in precisely this example. The torus fixed
points of $T^*\mathrm{Fl}(\mathbb C^N)$ are indexed by permutations. The
restriction of each elliptic stable envelope to these fixed points gives
a column of a matrix depending on equivariant and K\"ahler parameters
\cite{IntroAO}. Rim\'anyi, Smirnov, Varchenko and Zhou proved that, with
the mirror identification of fixed points and parameters, the restriction
matrix of the full flag is its mirror transpose \cite{MirrorRSVZ}.
Dinkins proved the corresponding statement for the vertex functions.
One first changes from the basis of solutions regular in the K\"ahler
chamber to the basis regular in the equivariant chamber using the
normalized stable-envelope matrix. The second basis consists of the
mirror vertices after exchanging parameters \cite{MirrorDinkins}. This
change of basis matters even at a self-mirror variety. An individual
vertex at one fixed flag need not be symmetric in its two sets of
arguments. Botta and Dinkins establish the analogous comparison for
finite type-$A$ bow varieties \cite{MirrorBottaDinkins}.

The flag example relates two questions raised by
Figure~\ref{fig:eigenfunction-diamond}. Termination asks which spectral
parameters make one chamber expansion a polynomial. Bispectrality asks
which operators act when those parameters themselves become variables.
At oval~5 both questions can be answered on the same set of dominant
integral weights. We start with that case and follow its two
degenerations before returning to the elliptic systems.
\input{sections/mirror-rational-trigonometric}
\input{sections/mirror-elliptic}

\input{sections/rep-miki}
\input{sections/rep-correction}
\input{sections/rep-hecke}
\input{sections/rep-kernel}
\input{sections/rep-limits}
\input{sections/rep-rotation}
\input{sections/rep-framing}
\input{sections/rep-framing-sheaves}
\input{sections/rep-miki-coproduct}

For the Calogero-Moser pair the continuation in
Section~\ref{sec:cm-ordered-periods} starts with a germ on each
ordering. We now describe the space of these initial values,
including the fibers over coincident labels.

\input{sections/rep-46-updates}

%% file: sections/mirror-rational-trigonometric.tex
\subsection{The trigonometric Ruijsenaars self-duality}
\label{sec:mirror-trigonometric-self}
The self-duality at oval~5 can already be read from the two unordered
spectra of a single point of the multiplicative Calogero-Moser space.
In the rank-one presentation $XL-qLX=uv^{\mathsf T}$, exchanging the
two matrices inverts $q$. On the chart of simple spectra, diagonalize
$X$ and order its eigenvalues. The top Wronskian then prescribes
$\det(zI-L)$, while its nested minors determine the Bethe roots of the
XXZ oper. Diagonalizing $L$ instead makes its former eigenvalues the
twists of a second oper, whose top Wronskian has the former twists
as its zeros \cite[\S4]{Zoo}. Thus the unordered data exchanged by the
reflection are the sites and the twist eigenvalues. A marking of the
second flag is needed to read off its individual roots. In a related
construction Mironov, Morozov, Runov, Zenkevich and Zotov proposed a
Fourier transform of the XXZ spectral parameter and established its
XXX/Gaudin limit \cite{MirrorMMRZZxxz}. Their separate comparison of a
Heisenberg chain with a reduced Gaudin model identifies the classical
spectral curves and their quantizations \cite{MirrorMMRZZxxx}. These
constructions concern the quantum spectral curve of the chain. The
particle eigenfunction at this oval solves the Macdonald equations.

Hamiltonian reduction gives a geometric origin for the two choices
of diagonalization \cite{MirrorFGNR,IntroOblomkov}. The corresponding
three-dimensional statement concerns the full-flag quiver. Its flavor
masses and Fayet-Iliopoulos parameters exchange roles under mirror
symmetry \cite{IntroGK}. The presentation by quantum tautological
classes identifies its localized quantum $K$-ring with functions on
the tRS level with those prescribed spectral coefficients
\cite{IntroKPSZ,IntroKZMirror}. In the oriented torus description
\eqref{eq:punctured-torus-S}, the inverse on the second holonomy
remembers the orientation of the cycle. The unordered site and twist
spectra in the quiver convention are related by the exchange described
in Section~\ref{amsframe:lower-mirror}.

There is a polynomial test of particle bispectrality at this oval.
For partitions $\lambda,\mu$ of length at most $N$, write
$P_\lambda(\,\cdot\,;q_{\rm s},t)$ for the monic Macdonald polynomial of
Section~\ref{sec:quantum-5}. At generic parameters its evaluations satisfy
\begin{equation}
 \frac{P_\lambda\bigl((q_{\rm s}^{\mu_i}t^{N-i})_{i=1}^N\bigr)}
      {P_\lambda\bigl((t^{N-i})_{i=1}^N\bigr)}
 =
 \frac{P_\mu\bigl((q_{\rm s}^{\lambda_i}t^{N-i})_{i=1}^N\bigr)}
      {P_\mu\bigl((t^{N-i})_{i=1}^N\bigr)} .
 \label{eq:mirror-macdonald-evaluation}
\end{equation}
The same point $(q_{\rm s}^{\lambda_i}t^{N-i})_i$ that specifies
the joint eigenvalues in \eqref{eq:qlow-macdonald} serves as the
evaluation point on the right. This is Macdonald's evaluation symmetry,
proved by Cherednik \cite{MirrorCherednik,MacdonaldBook}. Noumi and
Shiraishi construct the corresponding bispectral equations for a
formal series at generic spectral parameters \cite{NoumiShiraishi}.
The polynomial normalization in \eqref{eq:mirror-macdonald-evaluation}
keeps $q_{\rm s},t$ fixed. The reflected mass parameter in the wall
wavefunction is instead specified by the normalization in
\cite[\S3.4]{QEllBKK}.

\subsection{The rational Ruijsenaars and trigonometric Calogero-Moser pair}
\label{sec:mirror-mixed-lower}
Ruijsenaars identified the classical action-angle duality between the
Sutherland system and its rational relativistic partner
\cite{HistRuijIII}. Feh\'er and Ayadi subsequently realized the
different global forms of this duality by symplectic reduction of
cotangent bundles of the unitary group and its covers \cite{HistFA}.
Our complex oper chart keeps track of which variable becomes additive.
On the rRS side the positions are the eigenvalues of $G$ and the
multiplicative conserved data are the eigenvalues of $M$. On the tCM
side $M$ gives the multiplicative positions and $-G$ the additive
conserved data. The sign in $(G,M)\mapsto(M,-G)$ keeps the step $h$
fixed in the two rank-one relations of
Section~\ref{amsframe:lower-mirror}.

There are two distinct quantum statements here. For the particles,
the same normalized type-$A$ Heckman-Opdam function $\Phi(x,y)$ of
Section~\ref{sec:quantum-7} is an eigenfunction of commuting differences
in $x$ and commuting differential operators in $y$. The differential
system originates in the work of Heckman and Opdam \cite{MirrorHO}.
With $d\ne0$,
$u=x/d$, $k=c/d$ regular, and $\rho_i=k(N+1-2i)/2$, two of the
eigenvalue equations are
\[
 R_1^{(x)}\Phi=\Bigl(\sum_i e^{y_i}\Bigr)\Phi,\qquad
 \left[\sum_i\partial_{y_i}^2+
    k\sum_{i<j}\coth\!\left(\frac{y_i-y_j}{2}\right)
             (\partial_{y_i}-\partial_{y_j})\right]\Phi
     =\bigl(\langle u,u\rangle-\langle\rho,\rho\rangle\bigr)\Phi .
\]
The full difference family is the minuscule specialization of the
spectral equations of van Diejen and Emsiz \cite{QLowDE}. On
$u=\lambda+\rho$ the kernel is the normalized Jack polynomial in
$e^{y_1},\ldots,e^{y_N}$. The differences in $u$ then express its Pieri
relations. This explains why the same polynomial entry appears at both
ovals, with its arguments and spectral label on opposite sides.

For the spins, Mukhin, Tarasov and Varchenko construct a different
transform \cite{MirrorMTV}. It takes spaces spanned by
$x^{\lambda_i}p_{ij}(x)$ to spaces spanned by $z_a^u q_{ab}(u)$.
A regularized differential operator in $x\partial_x$ annihilating the
first space becomes a regularized difference operator for $u\mapsto u+1$
annihilating the second. Their transform matches the admissible Bethe
data for the corresponding dual trigonometric Gaudin and XXX problems.
The degrees, exponents and multiplicities prescribe the representations
and weight spaces in this statement. In the canonical oper sectors
of Sections~\ref{sec:oval7} and~\ref{sec:oval8} the top Wronskians
of these two kinds give respectively the rRS and tCM characteristic
levels \cite{Zoo}. The scalar function $\Phi$ has the particle
variables as arguments. The Gaudin/XXX transform acts on the spaces
encoding the spin spectral data.

\subsection{Rational self-duality}
\label{sec:mirror-rational-self}
At oval~9 both spectra are additive. In the Hamiltonian reduction
description of rational Calogero-Moser \cite{MirrorKKS,HistMoser},
the map $(G,L)\mapsto(L,-G)$ preserves $I-[G,L]$ and the symplectic
form $\operatorname{tr}(dL\wedge dG)$. Thus diagonalizing $L$ gives a
new particle configuration, with additive spectral parameters equal
to the negatives of the old positions. Applying the transformation
twice gives simultaneous negation. Wilson's adelic Grassmannian gives
another precise exchange \cite{HistWilson}. The two arguments of its
Baker-Akhiezer function are interchanged, and the associated matrix
operation in Wilson's conventions exchanges and transposes the two
matrices. That operation squares to the identity. Keeping track of the
transpose distinguishes Wilson's bispectral involution from the oriented
symplectic transformation used for our particle coordinates.

For the quantum particles on the line, the symmetric Dunkl kernel
$J_k(x,\xi)$ has $J_k(x,\xi)=J_k(\xi,x)$ at regular multiplicity
\cite{QLowDunkl,RoslerSurvey}. Thus every symmetric polynomial $p$
gives the pair of equations
\[
 p(\mathcal D^{(x)})J_k=p(\xi)J_k,\qquad
 p(\mathcal D^{(\xi)})J_k=p(x)J_k .
\]
Section~\ref{sec:quantum-9} gives the normalization at the origin and
the confluence from the kernel at ovals~7 and~8. On the rational Gaudin
side, the differential bispectral transform of Mukhin, Tarasov and
Varchenko exchanges the marked singularities and the exponential
parameters of spaces of quasi-polynomials. It relates critical points
and Bethe vectors of the corresponding $(\mathfrak{gl}_N,\mathfrak{gl}_M)$
dual Gaudin models \cite{MirrorMTVRational}. The particle kernel
and this Gaudin correspondence exhibit two meanings of the same
reflection at the rational end of the diamond.

%% file: sections/mirror-elliptic.tex
\subsection{Elliptic Ruijsenaars and its dual}
\label{sec:mirror-elliptic-rs}
At ovals~2 and~3 reflection exchanges an elliptic momentum with an
elliptic position. The classical question is which functions of the
dual coordinates give the spectral invariants of the original particles.
Fock, Gorsky, Nekrasov and Rubtsov formulated this question in terms of
Hamiltonian and Poisson reduction \cite{MirrorFGNR}. For two particles
Braden, Marshakov, Mironov and Morozov wrote the classical dual
explicitly. Its Hamiltonian is elliptic in momentum and trigonometric
in position \cite[\S4]{DualCMBMMM}. There is also a quantum calculation
with surface defects. Bullimore, Kim and the author coupled a
three-dimensional defect to a five-dimensional bulk. For two particles
their $S$ transformation takes the wave of the free-hypermultiplet
defect, which solves the dual equation, to the monodromy-defect wave
of ordinary eRS \cite[\S\S4.5--4.7]{QEllBKK}. This calculation fixes
the observables and boundary prescription in the gauge-theory comparison.
Mironov, Morozov and Zenkevich
related the XYZ and Ruijsenaars spectral curves by changing the
description of a compactified brane web \cite{IntroMMZSpectral}. A
comparison of periodic quantum chains also requires a map of their
representations and boundary conditions.

Mironov, Morozov
and Zenkevich distinguish the elliptic symmetric functions on which
the eRS operator acts in the spectral variable from the Schur-dual
family proposed for the KS reduction \cite{QUpMMZ,QUpMM}.
Theorem~\ref{thm:dual-all-rank-pieri} constructs a joint polynomial
eigenbasis of the KS reduction in every rank. A common wave for
this pencil and ordinary eRS would also have to satisfy the electric
equation in the spectral variables. On the ordinary eRS side van Diejen
and G\"orbe obtained a different finite problem by truncating the
argument lattice to bounded partitions. Their joint eigenfunctions are
polynomials in the joint spectral values \cite{MirrorBoundedRS}. This
lattice truncation gives no termination criterion for a generic
elliptic chamber wave. There are also elliptic kernels intertwining
Ruijsenaars difference operators in two sets of variables
\cite{MirrorKNS}. Such an identity compares the actions of two operators
on a kernel. To obtain a bispectral eigenfunction one must in addition
diagonalize one action and determine the operators on its spectral labels.

There is a bispectral theorem for quantum affine traces that makes this
distinction precise. For fixed tensor factors, a normalized trace of
intertwiners satisfies the Macdonald-Ruijsenaars and dual
Macdonald-Ruijsenaars equations, as well as the quantum KZB equations
and their duals \cite{MirrorESVTrace,MirrorSunTrace}. The trace symmetry
exchanges the two pairs of weight and level parameters and reverses and
dualizes the tensor factors \cite[Theorem~7.1]{MirrorESVTrace}.
To apply this theorem to ovals~2 and~3 one must specify the modules
and a scalar component, and identify the two resulting operators
with the ordinary eRS Hamiltonians and the KS pencil
\eqref{eq:dual-ers-partition-pencil} in the same normalization.

On the spin side, the dynamical transfer matrices
of Felder and Varchenko and the transfer-matrix realization of eRS
due to Hasegawa supply two related constructions
\cite{FVB,HasegawaRS}. Our fixed-position problem at~3 has $N!$ generic
joint eigenlines on the permutation representation. Identifying these
lines with eigenlines of an ordinary vertex XYZ chain requires a choice
of representation and compatible Bloch multipliers around both periods.
The rank-two marked-oper comparison in
Section~\ref{sec:diamond-signed-bloch} realizes specific signed and
periodic sectors and exhibits the obstruction at generic site data.

The following comparison separates two questions about the quantum
particles. On the two-particle partition lattice we construct the
change of basis explicitly and compute what it does to the KS
current. Off the lattice, a zero of that current determines the
normalized KS chamber wave. Testing the first electric equation on
its first three coefficients gives an obstruction that also applies
to a pair of adjacent particles in higher rank.

\input{sections/mirror-ers-electric-levels}

There is a consequence for quantization of this particular classical
map. For a scalar kernel with a regular semiclassical phase on its
graph, the principal symbol of an electric difference operator must
equal its leading eigenvalue pointwise on the graph. If that eigenvalue
depends only on the dual positions $x$, the pulled-back Hamiltonian
must therefore be constant when $x$ is fixed. For $N=2$, fix
$x_1=e^k$, $x_2=e^{-k}$ and vary $t_1=-t_2=T$. On the branch of
Proposition~\ref{prop:rank-two-mirror-trace} the first electric level is
\[
 2\cosh k-\frac{h^3}{4\sinh k}
             \left(\frac{\vartheta''}{\vartheta}\right)'(2T)+O(h^4).
\]
Its cubic coefficient varies with $T$. Hence for generic small nonzero
$h$ a kernel quantizing this graph cannot have scalar electric energy
depending on $x$ alone. Here $h$ is the classical coupling step, held
fixed when taking the principal symbol in the quantum shift $q_{\rm s}$.
This test concerns the chosen graph. A bispectral transform with a
different classical relation would have to be tested on its own graph.

\input{sections/mirror-ers-common-wave}
\input{sections/mirror-ers-polynomial-test}
\input{sections/mirror-ers-wall-test}
\input{sections/mirror-ers-lattice-observables}
\input{sections/mirror-ers-label-transform}
\input{sections/mirror-ers-chamber-test}
\input{sections/mirror-ers-chamber-rank}
\input{sections/mirror-ers-shifted-transform}

\input{sections/parabolic-mirror}

\subsection{Elliptic Calogero-Moser and its dual}
\label{sec:mirror-elliptic-cm}
Braden, Marshakov, Mironov and Morozov constructed the two-body dual
by taking one coordinate of the new canonical pair to be a function
of the old energy. Its conjugate enters the dual Hamiltonian through
an elliptic function whose modulus varies with that coordinate
\cite{DualCMBMMM}. Marshakov expressed dual Hamiltonians in terms of
theta coefficients on the original spectral Jacobian \cite{Mar}.
For the explicit elliptic-momentum KS reduction, Zotov proves
involution for any particle number \cite{ZotovKS2026}. In
Proposition~\ref{prop:oval4-wronskian-integrability} the same commuting
data are recovered from the zeros of a differential Wronskian.

A historical precedent for comparing monodromy data in two presentations
is Harnad's construction of dual isomonodromic deformations by moment
maps to loop algebras \cite{MirrorHarnad}. Here the comparison must also
identify a level of the particle Hamiltonians. At~4 the
Floquet oper gives two period characters for each horizontal line.
At~6 the Lax matrix gives a spectral cover, its eigenline, and the
action periods $\oint\lambda\,du$ in a choice of cycles. In rank two,
write $k=hc$ in the preceding trace and fix the lifted exponent $c$.
On the regular branch of Section~\ref{sec:rank-two-mirror-trace-differential}
its coefficient of $h^2$ is $P^2+\rho'(2s_0)$, with
$\rho=\vartheta'/\vartheta$. Up to an additive constant this is the eCM
energy $P^2-\wp(2s_0)$. Varying $T$ at fixed $c$ changes this energy.
Thus prescribing a single Floquet exponent cannot prescribe the
electric energy. A correspondence of levels must specify how the
remaining period data determine the coefficients of the spectral curve.

At the level of spin operators the small-step limit of the Felder
transports does give the Kronecker permutation Hamiltonians on the
same color space (Section~\ref{sec:diamond-transport-limit}).
A horizontal arrow between~4 and~6 would further relate this
representation to a specified elliptic Gaudin problem. For two
particles the permutation space has dimension two, while the
auxiliary zero-weight space of four fundamental
$\mathfrak{sl}_2$ sites has dimension six. The local Bethe equations
alone do not select a reduction. Such a reduction would have to
reproduce both eigenlines and their site eigenvalues at fixed input
data, including the prescribed constant-term to residue ratios
of the waves at~6
\cite{FVKZBCurve,HistFS,TV}.

A related elliptic duality is proved for connections on a specified
representation. Regard polynomials on $k\times n$ matrices first by
columns and then by rows. On the corresponding zero-weight module
with Cartan coefficients, the $\mathfrak{gl}_k$ KZB connection on
$n$ points and the $\mathfrak{sl}_n$ elliptic Casimir connection
at the parameters of \cite[Theorem~6.9]{MirrorTLY} differ by an explicit
closed Abelian one-form. This identifies the two connections for arbitrary
$k$ and $n$. A particle interpretation at ovals~4 and~6 would have to
recover the marked eCM levels described above. Its quantum form would
also have to produce a scalar wave satisfying both particle equations.
Theorem~\ref{thm:oval-four-joint-wave} supplies the dual particle wave
with all $N-1$ relative spectral parameters free near a strictly
ordered real label, for $h>0$, $g/h>0$ and small $|\omega|$.
We now test this particular wave against the quadratic eCM operator in
its spectral labels. We allow a scalar multiplier in the labels and
an arbitrary energy depending on the dual particle coordinates.

\input{sections/mirror-ecm-stationarity}
\subsubsection{The normalization of the label equation}
Theorem~\ref{thm:mirror-ecm-heat} follows directly from the interlacing
integral in Section~\ref{sec:mirror-ecm-heat}. To compare its two
normalizations write
\[
 Z=|\Delta(A)|^k F_N(A;0),\quad \Psi_N=Z\Phi_A(c),\quad
 H=\mathsf I_2(\omega)-\mathsf I_1^2/2,\quad
 D_c=\tfrac12\sum_i c_i^2,\quad \kappa=(k-1)h^2 .
\]
\begin{proposition}\label{prop:label-heat-gauge}
Under the hypotheses of Theorem~\ref{thm:mirror-ecm-heat}, where
$Z\ne0$, the wave with value one at $c=0$ satisfies
\[
 \bigl(Z^{-1}HZ-\kappa\omega\partial_\omega\log Z\bigr)\Phi_A(c)
   =(-D_c+\kappa\omega\partial_\omega)\Phi_A(c).
\]
\end{proposition}
\begin{proof}
Substitute $Z\Phi_A(c)$ in equation~\eqref{eq:mirror-ecm-heat} and
apply the product rule. The logarithmic derivative acts by multiplication.
The conjugation of the kinetic energy also contributes the first-order
term $-\sum_i(\partial_{a_i}\log Z)\partial_{a_i}$. At $k=1$ the
heat coefficient vanishes, and at $\omega=0$ the modulus derivative
multiplied by $\omega$ vanishes by regularity.
\end{proof}

\input{sections/mirror-ecm-rank-descent}

\paragraph{Operator transfer and the scalar spectral problem.}
The preceding obstruction concerns multiplication by a scalar energy
in $c$. For the full particle algebra, Theorem~\ref{rep:46-transfer}
gives a different answer in every rank. With the normalization of
\eqref{eq:mirror-ecm-heat}, the change of variables $Y_i=e^{-ha_i}$
and the same $\Psi_N$, we have coefficientwise
\[
 (C_0^{-1}C_j)_c\Psi_N=m_j(Y)\Psi_N,\qquad
 (\overline B_r)_c\Psi_N=\mathsf I_r(\omega)_A\Psi_N .
\]
Passing products through the kernel reverses their order. The
$\overline B_r$ are the corrected coordinates of~\eqref{rep:46-B}.
Already the quadratic combination acts on this kernel as
$-\tfrac12\sum_i c_i^2+(k-1)h^2\omega\partial_\omega$ by
\eqref{rep:46-heat}. This accounts for the derivative in the label
equation. A stationary bispectral eigenfunction with scalar
energies on both sides at generic coupling would require a
different construction.

Theorem~\ref{rep:46-sheaf} describes the global algebra underlying
this comparison. The corrected coordinates are global, whereas
$H_j$ change by the ratios~\eqref{rep:46-deck}. The two periods
of the equations act on particle functions by an exponential
multiplier and a translation with a theta factor
(Corollary~\ref{rep:46-two-periods}). The comparison also respects
splitting the particles into blocks. On one side the theta
sections multiply before normalization. On the other the
quadratic integral acquires one potential for each pair across
the cut, as in~\eqref{rep:cm-match}. The change of basis in
Theorem~\ref{rep:cm-bridge} compares these splittings on a
fully refined module in a fixed chamber.
Theorems~\ref{rep:cm-wall-thm} and~\ref{rep:cm-rotation}
give the finite exchanges and the cyclic change of lift of
the individual branches. The latter involves the shifted label
$c_1+g-h$. Selecting a combination of these branches with
prescribed global boundary conditions remains open.
In Section~\ref{rep:46-transform-global} we retain the ordered
solutions through collisions and give an invertible transform on
a dynamical cover (Theorem~\ref{rep:46-gaussian-inverse}).
The obstruction in Proposition~\ref{rep:46-compact-obstruction}
explains why the individual periods still matter.

\subsection{What is exchanged at the double-elliptic apex?}
\label{sec:mirror-apex}

\subsubsection{The two-body self-duality and the KS Hamiltonian}
Mironov and Morozov ask for a family of Hamiltonians which is elliptic
in both sets of variables and is taken to itself by Ruijsenaars duality
when the two elliptic moduli are exchanged \cite{QUpMM}. There is an
explicit classical answer for two particles after removing the center
of mass. In the notation of Braden, Marshakov, Mironov and Morozov, their
two relative coordinate-momentum pairs obey
\[
 H(p,q\mid\widetilde k,k)=\operatorname{cn}(Q\mid\widetilde k),
 \qquad
 H(P,Q\mid k,\widetilde k)=\operatorname{cn}(q\mid k).
\]
Here $p$ is the relative momentum in their notation. The same function
$H$ occurs twice, and each energy determines the other position locally.
The modulus of the Jacobi function of momentum in $H$ depends on the
position and the coupling \cite[\S5, (68)--(70)]{DualCMBMMM}.
In our surface oper the single relative Hamiltonian is $O_1/O_0$.
Identifying these descriptions would require a change of canonical
variables and a normalization of the energy, even in rank two. The
classical formula above gives no stationary bispectral kernel for the
quantum KS pencil. Theorem~\ref{thm:dell-full-quantum} gives commuting
left-normalized quantum KS modes in every rank at generic coupling,
as a formal identity in $\omega$ with $p$ fixed.
Theorem~\ref{thm:dell-all-rank-laumon} supplies a formal joint wave
in the position variables. Bispectrality also requires a family of
operators acting on the spectral labels of that wave.

Zotov makes this distinction explicit in his introduction
\cite[\S1]{ZotovKS2026}. He proves Poisson commutativity in every rank
for the KS systems with elliptic momenta and trigonometric or rational
positions. He leaves open the relation of the full KS Hamiltonians to
the proposed self-dual system. There is also positive evidence in
higher rank on the Seiberg-Witten side. The theta Hamiltonians on the
spectral Jacobian have a period matrix that varies with the integrals.
For three particles the theta identities implying their commutativity
were proved in \cite[\S4]{DELLSWTheta}. This gives a family of commuting
Hamiltonians to compare with the KS levels. Self-duality would further
identify the position observables in each description with the commuting
Hamiltonians in the other.

\subsubsection{A comparison on the Ruijsenaars boundary}
At $\omega=0$ the KS pencil becomes the ordinary eRS pencil. At $p=0$
we can compare its polynomial eigenfunctions directly with the family
obtained by letting ordinary eRS act in the spectral variable.
Mironov, Morozov and Zenkevich relate the two families by Schur
duality in the algebra of symmetric functions, before specializing
the power sums to $N$ variables. Their prescription includes
transposing the partition and exchanging the coupling and the shift
\cite{QUpMMZ,QUpMM}.
One can see the effect in a single coefficient for every $N\ge2$.

Take the partition $(2)$, write $Q=q_{\rm s}$ as in
Section~\ref{sec:quantum-2}, and use the monic normalization for both
polynomials. Each has coefficient one on $\sum_i x_i^2$.
Proposition~\ref{prop:dual-rs-one-row} gives the coefficient of
$\sum_{i<j}x_ix_j$ in the KS wave $P_{(2)}$ as
\[
 \frac{b_1^2}{b_2}
 =\frac{\Theta_\omega(t)\Theta_\omega(Q^2)}
        {\Theta_\omega(Q)\Theta_\omega(Qt)} .
\]
In the dual eRS polynomial
$E_{(2)}$ this coefficient is two minus the same quotient with $Q$ and
$t$ exchanged \cite[\S6.2]{QUpMM}. At $\omega=0$ both coefficients
equal $(1+Q)(1-t)/(1-Qt)$. Expanding
$\Theta_\omega(v)=1-v+\omega(v^2-v^{-1})+O(\omega^2)$ gives
\begin{equation}\label{eq:mirror-dell-degree-two}
 [\omega]\bigl(P_{(2)}-E_{(2)}\bigr)
 =-\frac{(Q-t)^2(Q-1)(t-1)(Qt+1)}{Q^2t^2}
   \sum_{i<j}x_ix_j .
\end{equation}
Thus the same trigonometric polynomial has two different elliptic
continuations in this normalization at generic parameters. A scalar
rescaling cannot account for the difference, since both leading
coefficients are one. The Schur transformation provides a boundary
condition on a putative bispectral transform with both elliptic
parameters present.

The full quantum KS currents also admit an exchange on the
specialization $t=q_{\rm s}$. In \eqref{eq:dell-full-schur-kernel} the
two elliptic Vandermondes use $p$ and $\omega$ on opposite sides.
This supplies a local scalar kernel in every rank at that coupling.
Its construction uses the equal-shift conjugation, with no assertion
of a classical exchange of the marked flags.

There is an elementary exchange in every rank when the interaction
is turned off. At $t=1$ the current \eqref{eq:qup-dell-current}
factors over the particles. On logarithmic covers take
$\Psi(x,a)=\exp\bigl(\sum_i\log x_i\log a_i/\log q_{\rm s}\bigr)$
with $\log q_{\rm s}\ne0$. A shift of $x_i$ then multiplies $\Psi$ by
$a_i$, and a shift of $a_i$ multiplies it by $x_i$. Hence
\[
 \mathcal D^{(x)}_{p,\omega}(z)\Psi
   =\prod_i\Theta_\omega(za_i)\Psi,\qquad
 \mathcal D^{(a)}_{\omega,p}(z)\Psi
   =\prod_i\Theta_p(zx_i)\Psi .
\]
Taking ratios of modes gives both free particle pencils wherever
their constant modes are invertible. The interacting case requires
an exchange that survives at generic $t$.

\subsubsection{The spin-DELL proposal and the marked flag}
Gorsky, Koroteeva, Shakirov and the author proposed a different
interpretation of the dual frame using a periodic brane web
\cite[\S3, Figs.~3--4]{QUpInoz}. A quarter-turn exchanges the two
directions of the web, hence the electric and magnetic parameters.
In that paper the coupling is inverted as well. This exchange
is distinct from a Fourier transform within either frame. Already
for $U(2)$ the rotated web is a two-node Abelian quiver with a
decoupled diagonal $U(1)$ \cite[\S1.1.1]{KS}.
A rectangular web can exchange particle number with spin multiplicity.
Their example exchanges four particles of spin $\tfrac12$ with two
particles of spin $\tfrac32$. Their candidate invariant web is square and
carries $N$ particles of spin $(N-1)/2$. This is a prediction for the
family with spin. It leaves open which coupled spin system and which
reduction, if any, realize the bispectral dual of our spinless KS pencil
at fixed particle number. The parabolic construction supplies a
test of this proposal. At the two limits the covering degree and
the framing length are exchanged (Section~\ref{sec:surface-mirror}).
A comparison with spin must specify where the framing is supported,
how its fibers are identified and which flat quotient cuts out the
retained ideal. Equality of characteristic curves alone leaves
these choices undetermined.

There is a concrete issue already at the level of the proposed operator.
For $L$ quiver nodes the current written in \cite[(3.1)]{QUpInoz} in
the square case and in \cite[version~3, \S3.5, (3.22)]{KS} for general
$L$ has independent summation variables at each node. Its summand is a
product of node factors, so the current factorizes as
\[
 \widehat{\mathcal O}^{S}(z)
    =\prod_{a=1}^{L}\widehat{\mathcal O}^{(a)}(z).
\]
This gives a product of spinless currents. Interactions between
neighboring nodes would have to enter through the bifundamental matter.
The web predicts a duality of such coupled systems. A proof for the
particle operators would have to exhibit the couplings and a common
eigenfunction on specified representations.

The oper gives a geometric test for either proposal. In the
compactified gauge theory the spectral curve lies on a polarized
Abelian surface whose two periods can mix \cite{IntroBGOR,HistBH}.
For the KS current \cite{KS,GZ} a centered configuration $Z\subset S$
determines the support curve on the dual Abelian surface
\[
 \bigl\{\alpha\in\widehat S\mid
       H^0(S,I_Z\otimes M\otimes\mathcal P_\alpha)\ne0\bigr\}.
\]
Its coordinates are $[O_0:\cdots:O_{N-1}]$. For $N>2$ these give a
Lagrangian fibration under the smooth-member hypothesis of
Corollary~\ref{cor:dell-centered-integrability} \cite{GulbrandsenKummer}.
Theorem~\ref{thm:dell-retained-darboux} also gives separated coordinates
from $N-1$ retained columns on the nonempty finite chart under the
additional generic distinct-character condition. Recovering the marked
configuration requires a local inverse even after ordering the points
(Proposition~\ref{prop:dell-retained-degree}). In rank three a proposed duality can
therefore be tested on both $O_1/O_0$ and $O_2/O_0$ and on the
length-two scheme cut out by the retained columns. To transport the
oper it must also recover the ordered flag with its marked starting row.
For a spin target this comparison requires a specified symplectic leaf
and any reduction used to match the particle dimensions. For the stationary affine Laumon wave \cite{LaumonELS}, the mixed
$p\omega$ identity in the position variables already follows by taking
that coefficient of the pencil in Theorem~\ref{thm:dell-all-rank-laumon}.
In particular, the first variation includes $E_r^{(0)}D_0^{(1)}$ from
its zero mode. The open quantum question is to construct operators in
the spectral labels for which the same wave, or a specified transform
of it, also satisfies the dual equations and specializes to both
Ruijsenaars problems.

%% file: sections/mirror-ers-electric-levels.tex
\subsubsection{The electric levels in magnetic variables}
\label{sec:mirror-ers-electric-levels}
On the regular marked chart there is a formula for every electric
Hamiltonian in the magnetic data $(t_a,x_a)$. We use the additive
Wronskians $D_k$ of Section~\ref{sec:dual2-exact-symplectic}, the
compatible lifts used there and the electric coupling $-h$. Take the
empty Wronskian to be one and put
\[
 F_k(v)=\frac{D_k(v+h)D_{k-1}(v)}
               {D_k(v)D_{k-1}(v+h)},\qquad
 f(v)=\frac{\vartheta(v)}{\vartheta(v+h)} .
\]
Choose disjoint small disks around the lifted zeros of $D_N$ at a
reference configuration. They contain no zeros of $D_{N-1}(v+h)$,
and differences of points of the disks avoid the poles of $f$.
Let $\Gamma$ be the union of their positively oriented boundaries.
The same contours work throughout a neighborhood of that configuration.

\begin{proposition}\label{prop:mirror-ers-electric-levels}
For $1\le r\le N$, the pullback of the $r$th ordinary eRS Hamiltonian
under the site-kernel map is
\begin{equation}\label{eq:mirror-ers-electric-levels}
 \frac{1}{r!}
 \left(\frac{x_N\vartheta'(0)}{\vartheta(h)}\right)^{\!r}
 \int_{\Gamma^r}
 \prod_{a=1}^{r} F_N(v_a)\frac{dv_a}{2\pi i}
 \prod_{a\ne b} f(v_a-v_b).
\end{equation}
Fixing these $N$ values fixes the whole electric characteristic
polynomial as a function of its spectral parameter. The last value is
$\prod_a x_a$. Prescribing this central momentum leaves $N-1$
electric levels to fix.
\end{proposition}
\begin{proof}
By \eqref{eq:dual2-cofactor-momentum} the residue $r_i$ in the electric
matrix is $x_N\operatorname{res}_{v=z_i}F_N(v)\,dv$. For any index set
$I$ of size $r$, the elliptic Cauchy determinant gives
\[
 \det [B_{ij}(u)]_{i,j\in I}
 =\frac{\vartheta(w+rh)}{\vartheta(w)}
   \left(\frac{\vartheta'(0)}{\vartheta(h)}\right)^{\!r}
   \prod_{i\in I}r_i\prod_{\substack{i\ne j\\i,j\in I}} f(z_i-z_j),
 \qquad w=u-(N-1)h .
\]
The $f$ factors cancel the interactions between pairs inside $I$ in
the product of the diagonal residues, leaving exactly the eRS product
over $i\in I$, $j\notin I$. Summing the principal minors therefore
gives the electric Hamiltonian times $\vartheta(w+rh)/\vartheta(w)$.
In the multiple residue, repeated sites contribute zero because
$f(0)=0$. Each remaining subset occurs $r!$ times, proving the formula.
The top coefficient follows from $\det B$ in
Proposition~\ref{prop:oval-two-kernel-lax}. The resulting functions
commute on the chart and are independent on a dense open subset by
local symplecticity and generic independence of the ordinary eRS
Hamiltonians.
\end{proof}

These observables can be distinguished directly from the normalized
magnetic Hamiltonians $\Omega_j/\Omega_0$ of
\eqref{eq:diamond-abel-ell}. A common rescaling $x_a\mapsto c x_a$
multiplies $D_k$ by $c^{\binom{k}{2}}$. It leaves the magnetic current
$\mathcal O$ and every $F_k$ unchanged, while
\eqref{eq:mirror-ers-electric-levels} scales by $c^r$. There is also
a distinction after fixing the electric central momentum. Fixing the
magnetic levels fixes the unordered divisor of $D_N$. On the marked
chart its ordered zeros $z_i$ and the electric momenta $Y_i$ are local
coordinates by \eqref{eq:dual2-exact-symplectic}. At fixed $z$ the
$r$th electric Hamiltonian is a sum of nonzero multiples of
$\prod_{i\in I}Y_i$ over $|I|=r$. For $0<r<N$ these monomials
remain distinct and nonconstant on each torus $\prod_iY_i=\mathrm{const}$.
Thus even on this slice none of the first $N-1$ electric levels is
determined by the magnetic Hamiltonian values alone. The adjacent
Wronskian in the residue formula supplies the additional flag data.

For the two-particle trace one can dispense with the site disks
altogether. Choose a period parallelogram with lower edge
$[v_0,v_0+1]$ containing the chosen two site lifts and $t_1-h$ in
its interior. On this branch
\begin{equation}\label{eq:mirror-ers-trace-period}
 H=x_1+\frac{x_2\vartheta'(0)}{\vartheta(h)}
       \frac{1-e^{-2\pi i h}}{2\pi i}
       \int_{v_0}^{v_0+1}
       \frac{D_2(v+h)\vartheta(v-t_1)}
            {D_2(v)\vartheta(v+h-t_1)}\,dv .
\end{equation}
Indeed $F_2(v+1)=F_2(v)$ and $F_2(v+\tau)=e^{-2\pi i h}F_2(v)$.
At the third pole $t_1-h$ the residue of $x_2 F_2(v)\,dv$ is
$-x_1\vartheta(h)/\vartheta'(0)$, since
$D_2(t_1)/D_2(t_1-h)=x_1/x_2$. Integrating around the
parallelogram gives \eqref{eq:mirror-ers-trace-period}. This is
the trace \eqref{eq:rank-two-mirror-trace}, evaluated without solving
for either site. In the weak-step limit the integrand tends to one
on the contour and $H$ tends to $x_1+x_2$. At finite step the integral
retains the dependence on the magnetic momenta.

The same residue argument computes the first Hamiltonian by a single
contour at each successive rank. At a zero $y$ of $D_{k-1}$,
the adjacent-minor relation of Section~\ref{sec:dual2-exact-symplectic}
gives
\[
 x_k\operatorname*{res}_{v=y-h} F_k(v)\,dv
   =-x_{k-1}\operatorname*{res}_{v=y}F_{k-1}(v)\,dv .
\]
Thus the first Hamiltonian at rank $k$ is the first at rank $k-1$ plus
the lower-edge integral in \eqref{eq:mirror-ers-trace-period} with
$x_2 F_2$ replaced by $x_k F_k$, whenever the chosen lifts of the
zeros of $D_k(v)$ and $D_{k-1}(v+h)$ lie in that parallelogram.
The initial value at rank one is $x_1$. These formulas give the
electric levels on the marked cover and retain its choice of lifts.

%% file: sections/mirror-ers-common-wave.tex
\subsubsection{A common eigenfunction at the Schur specialization}
\label{sec:mirror-ers-schur}
There is a specialization at which both particle equations can be
solved in every rank. Write $Q=q_{\rm s}$ and set $t=Q$. Use $X$ for
the ordinary eRS coordinates and $x$ for the coordinates of the dual
pencil. The reflected systems have the same elliptic parameter,
$\omega=p$. The calculation below also holds with the two parameters
chosen independently. Put
\[
 \Delta_p(X)=\prod_{i<j}(-X_j)\Theta_p(X_i/X_j),\qquad
 \Delta_0(X)=\Delta(X).
\]
On logarithmic covers, with $\log Q\ne0$, define
\begin{equation}\label{eq:mirror-ers-schur-wave}
 \Psi(X,x)=
 \frac{\det_{i,j}\!\left[
    \exp\!\left(\frac{\log X_i\log x_j}{\log Q}\right)\right]}
      {\Delta_p(X)\Delta(x)} .
\end{equation}
A shift by $Q$ adds the chosen $\log Q$ on either cover. The
quotient is symmetric in each set of variables. We work off its
denominators and extend meromorphically.

\begin{proposition}\label{prop:mirror-ers-schur}
For $t=Q$ the wave \eqref{eq:mirror-ers-schur-wave} satisfies
\[
 \mathsf D^{(X)}_r\Psi=e_r(x)\Psi,\qquad
 \mathcal D^{(x)}_{0,\omega}(v)\Psi
       =\prod_i\Theta_\omega(vX_i)\Psi .
\]
In the second equation, division of each Fourier coefficient by the
constant coefficient gives the eigenvalues of the normalized dual
pencil wherever that constant coefficient is nonzero.
\end{proposition}
\begin{proof}
In $\Delta_p(X)$, shifting both variables of a pair contributes $Q$.
Shifting only $X_i$ contributes $\Theta_p(QX_i/X_j)/\Theta_p(X_i/X_j)$
when $j$ is unshifted, for either order of $i,j$, by theta inversion.
Thus \eqref{eq:quantum-ers-family} is
$\Delta_p(X)^{-1}e_r(T_1,\ldots,T_N)\Delta_p(X)$. On the dual
side, the factor $\Delta(Q^{n_1}x_1,\ldots,Q^{n_N}x_N)/\Delta(x)$
in \eqref{eq:qup-alternant} gives
$\Delta(x)^{-1}\prod_i\Theta_\omega(vT_i)\Delta(x)$.
A shift of $X_i$ in one term of the determinant multiplies that term
by $x_{\sigma(i)}$, and a shift of $x_j$ multiplies it by
$X_{\sigma^{-1}(j)}$. The two symmetric functions of the shifts
therefore act by the displayed eigenvalues on every term.
\end{proof}

For two particles the numerator has just the two terms corresponding
to the two orderings. For arbitrary rank, setting
$X_i=Q^{\lambda_i+N-i}$ on compatible lifts turns the numerator divided
by $\Delta(x)$ into the Schur polynomial $s_\lambda(x)$ by the Weyl
character formula. This fixes the dual polynomial normalization up to
the displayed scalar $1/\Delta_p(X)$. In the opposite specialization
$x_i=Q^{\lambda_i+N-i}$, the ordinary eRS wave is proportional to
$s_\lambda(X)\Delta(X)/\Delta_p(X)$. The factor
$\Delta(X)/\Delta_p(X)$ is essential at nonzero $p$.
This construction uses the conjugation at $t=Q$ and supplies no
continuation of the kernel to generic coupling. Taking the classical
limit along $t=Q$ also sends $t$ to one. The result therefore does not
identify the semiclassical graph at fixed nonzero interaction.

%% file: sections/mirror-ers-polynomial-test.tex
\subsubsection{An obstruction on the partition lattice}
\label{sec:ers-mirror-polynomial-test}
Consider the stationary pencil \eqref{eq:dual-ers-partition-pencil} in
$x$ and the first ordinary eRS operator \eqref{eq:quantum-ers-family}
in $s$. Put $Q=q_{\rm s}$ and take $s_i=t^{N-i}Q^{\lambda_i}$. The
usual Macdonald boundary condition asks that the wave at this point
be a nonzero scalar times a monic homogeneous symmetric polynomial
with leading monomial symmetric function $m_\lambda$ and the dual
eigenvalue prescribed by $d_\lambda$. Allow the scalar to depend
on the partition and all parameters. The eRS eigenvalue may be any
function of $x$. Assume the boundary is regular, so that values of the
wave across a wall are finite wherever an outgoing coefficient vanishes.
These conditions already give a test independent of the choice of the
scalars.

\begin{proposition}\label{prop:ers-mirror-polynomial-obstruction}
For generic $Q,t$ and a formal nonzero elliptic parameter $\omega$,
the two stationary equations admit no common wave with this partition
boundary condition, in any rank $N\ge2$. The conclusion includes the
mirror specialization $p=\omega$ of the parameter in the ordinary
eRS operator.
\end{proposition}
\begin{proof}
At the empty partition only the shift of $s_1$ survives in
$\mathsf D_1(p)$. Indeed, every later shift has the numerator
$\Theta_p(ts_i/s_{i-1})=\Theta_p(1)=0$. Since the vacuum polynomial
is $1$ and the next one is $e_1(x)=\sum_i x_i$, the eRS eigenvalue
is a nonzero constant times $e_1(x)$. At the partition $(3)$ the
only surviving shifts give $(4)$ and $(3,1)$. Consequently
$e_1P_{(3)}$ must be in the span of those two waves.

First set $N=2$ and write $e_2=x_1x_2$. The wave at $(3,1)$ is the
determinant twist $e_2P_{(2)}$ by Proposition~\ref{prop:dual-rs-one-row}
and generic simplicity at the trigonometric point. With the $b_j$ of
that proposition put $c_m=b_1 b_{m-1}/b_m$ and $d_4=b_2^2/b_4$.
Comparing the coefficients of $x_1^4$ and $x_1^3x_2$ forces the two
coefficients in the putative relation. The middle monomial gives
\begin{equation}\label{eq:ers-mirror-forbidden-wave}
 e_1P_{(3)}-P_{(4)}-(1+c_3-c_4)e_2 P_{(2)}=R e_2^2,\qquad
 R=2c_3-d_4-(1+c_3-c_4)c_2 .
\end{equation}
At $\omega=0$ the residual coefficient $R$ vanishes. To compute its
first correction, use $b_j/b_{j-1}=\Theta_\omega(tQ^{j-1})/\Theta_\omega(Q^j)$
and $\Theta_\omega(v)=1-v+\omega(v^2-v^{-1})+O(\omega^2)$. Substitution gives
\begin{equation}\label{eq:ers-mirror-forbidden-coefficient}
 [\omega]R=
 \frac{(t-Q)^2(Q-1)^3(Q+1)(t-1)(Q^3t+1)(Q^2+Q+1)}
      {Q^4t(Qt-1)(Q^2t-1)} .
\end{equation}
This coefficient is generically nonzero, so the span misses the $(2,2)$ wave. Rescaling individual lattice values
preserves their span.

To see why the two-variable test also applies in higher rank, set the
last $x$ variable to zero. For any homogeneous polynomial $f$ write
$f|_0$ for its restriction. In the last row of the alternant
\eqref{eq:qup-alternant} only the entry of degree zero survives.
For $\lambda_N=0$ this gives
\[
 \left.(D_N(v)f)\right|_0=\Theta_\omega(v)D_{N-1}(tv)(f|_0),
 \qquad
 d_{\lambda,N}(v)=\Theta_\omega(v)d_{\lambda,N-1}(tv),
\]
where the subscripts on $D_N(v)$ and $d_{\lambda,N}(v)$ here indicate
the number of variables. Equivalently, in the sum over shifts the Vandermonde quotient
contributes the extra factor $t^{\sum_{i<N}n_i}$, changing $v$ to $tv$
in the lower-rank current. The pencil says that $D_N(v)f/d_{\lambda,N}(v)$
is independent of $v$. Restriction therefore gives the lower-rank
pencil, with its constant mode obtained in the argument $tv$.
The leading monomial survives for every partition of length at most
two used above. Iteration gives the same monic
rank-two waves. Indeed the ordinary Macdonald eigenvalues at $\omega=0$ are
simple on each fixed degree for generic $Q,t$, so their normalized
eigenvectors have at most one formal continuation. The hypothesized
eRS span relation would restrict to \eqref{eq:ers-mirror-forbidden-wave}
with zero right side.
\end{proof}
For the Schur-dual functions $E_\lambda$, the elliptic Pieri rule in
\cite[(32)--(37)]{QUpMMZ} gives precisely the allowed shifts of the
ordinary eRS operator. Proposition~\ref{prop:ers-mirror-polynomial-obstruction}
identifies what goes wrong if one uses the KS polynomial in its place.
The next test isolates the role of the walls. We then compute the change
of polynomial basis in two variables and test ordinary eRS on the KS
wave at generic spectral characters.

%% file: sections/mirror-ers-wall-test.tex
\subsubsection{The two-particle obstruction away from the walls}
\label{sec:mirror-ers-interior}
Could a pole on a partition wall supply a missing term when a shift
coefficient vanishes? In two particles the obstruction can be detected
using only strictly dominant labels.

\begin{proposition}\label{prop:mirror-ers-interior}
For the generic parameters of
Proposition~\ref{prop:ers-mirror-polynomial-obstruction}, suppose the
wave at the five labels
\[
 (2,0),\quad (3,0),\quad (4,0),\quad (2,1),\quad (3,1)
\]
is a nonzero scalar multiple of the corresponding monic KS
polynomial at each label. Then the first ordinary eRS equation cannot
hold at both $(2,0)$ and $(3,0)$ with the same eigenvalue $E(x)$.
No assumption on the wave at a wall or outside the dominant chamber
is required.
\end{proposition}
\begin{proof}
Write $P_{(d)}$ for the two-variable one-row wave and $e_2=x_1x_2$.
Both forward shifts at each of the two test points have finite,
generically nonzero coefficients and lead to the listed labels. The
two eRS equations would give scalars $a,b,c,d$ with $a,c\ne0$ such that
\[
 \begin{aligned}
 E(x)P_{(2)}&=aP_{(3)}+b\,e_2P_{(1)},\\
 E(x)P_{(3)}&=cP_{(4)}+d\,e_2P_{(2)} .
 \end{aligned}
\]
The homogeneous polynomials $P_{(2)}$ and $P_{(3)}$ are generically
coprime. Indeed, at $t=Q$ they become
$\sum_{j=0}^{m} x_1^{m-j}x_2^j$ for $m=2,3$. Their dehomogenizations
have as roots the nonidentity third and fourth roots of unity,
respectively, and neither form vanishes at $[1:0]$. Thus their
resultant is generically nonzero. The first equation expresses $E$
as a rational function, and its reduced denominator must divide both
$P_{(2)}$ and $P_{(3)}$. Consequently $E$ is a symmetric homogeneous
polynomial of degree one. Its $x_1$ coefficient is $a\ne0$, so
$E=a(x_1+x_2)$. The second equation now contradicts
\eqref{eq:ers-mirror-forbidden-wave}.
\end{proof}
A common determinant twist translates all five labels by $(n,n)$
and multiplies their waves by $e_2^n$. The same test therefore works
with both parts positive. Any different boundary prescription that
retains a scalar common wave must change some of its strictly
dominant KS specialization data.

%% file: sections/mirror-ers-lattice-observables.tex
\subsubsection{The spectral operator forced by the two-particle KS waves}
There is an exact alternative if one keeps the KS waves and asks which
operator on their spectral labels has eigenvalue $x_1+x_2$.
For a dominant pair $(m,n)$ put $d=m-n$. By
Proposition~\ref{prop:dual-rs-one-row} its monic wave is
$(x_1x_2)^n P_{(d)}(x)$. In this normalization the required operator
on functions of the labels is
\begin{equation}\label{eq:mirror-ers-lattice-observable}
 f(m,n)\ \longmapsto\
 \sum_{j=0}^{\lfloor(d+1)/2\rfloor} A_{d,j}\,
                 f(m+1-j,n+j).
\end{equation}
Its coefficients are determined without solving any difference
equations. Write $c_{d,k}=b_kb_{d-k}/b_d$ for $0\le k\le d$ and set
it to zero otherwise. Starting at $k=0$, take
\[
 A_{d,k}=c_{d,k}+c_{d,k-1}
          -\sum_{j=0}^{k-1} A_{d,j}c_{d+1-2j,k-j},
 \qquad 0\le k\le\lfloor(d+1)/2\rfloor .
\]
Indeed the symmetric homogeneous polynomials
$(x_1x_2)^jP_{(d+1-2j)}$ have distinct leading monomials and form a
basis in degree $d+1$. Expanding $(x_1+x_2)P_{(d)}$ in that basis
and comparing coefficients of $x_1^{d+1-k}x_2^k$ gives the recursion.
The second operator $f(m,n)\mapsto f(m+1,n+1)$ has eigenvalue
$x_1x_2$. It commutes with \eqref{eq:mirror-ers-lattice-observable}
because $d$ is unchanged. These two operators and the specified KS
pencil consequently have a common wave on the dominant lattice for
generic coupling. At $(3,0)$ the coefficient of the shift to $(2,2)$,
which is absent in ordinary eRS, is $A_{3,2}=R$ in \eqref{eq:ers-mirror-forbidden-wave}. This
construction determines the spectral operator on the lattice.
Section~\ref{sec:mirror-ers-label-transform} gives its relation to the
ordinary lattice eRS operators. Section~\ref{sec:ers-generic-character-test}
extends the shift formula to a formal wave at continuous characters.

%% file: sections/mirror-ers-label-transform.tex
\subsubsection{A transform on the two-particle partition lattice}
\label{sec:mirror-ers-label-transform}
In two particles the change of spectral labels can be constructed in
every degree. Take $s=(tQ^m,Q^n)$ with $m\ge n$ and put $d=m-n$.
Write $e_1=x_1+x_2$, $e_2=x_1x_2$. Take $p=\omega$ for the mirror
comparison. The construction also makes sense with the two elliptic
parameters independent. We work at generic parameters, or formally
near $p=\omega=0$, so that all denominators below are invertible.

By \eqref{eq:quantum-ers-family} the coefficients of the two shifts in
the first ordinary eRS operator, in decreasing order of the two
coordinates, are
\[
 a_d=\frac{\Theta_p(t^2Q^d)}{\Theta_p(tQ^d)},\qquad
 b_d^{\rm el}=t\,\frac{\Theta_p(Q^d)}{\Theta_p(tQ^d)} .
\]
The expression for the second coefficient follows by theta inversion.
At the wall $d=0$ it is zero. The second operator is $t$ times the
simultaneous shift $(m,n)\mapsto(m+1,n+1)$. Put
\[
 g_{m,n}=\frac{t^{-n}}{\prod_{j=0}^{d-1}a_j},\qquad
 u_d=\frac{a_{d-1}b_d^{\rm el}}{t}\quad(d\ge1),\qquad u_0=0 .
\]
After conjugation by this diagonal gauge, the lattice operators act by
\begin{align}
 (g^{-1}\mathsf D_1 g)f(m,n)
       &=f(m+1,n)+u_d f(m,n+1), \notag\\
 (g^{-1}\mathsf D_2 g)f(m,n)
       &=f(m+1,n+1).
 \label{eq:ers-lattice-two-shifts}
\end{align}
At $d=0$ we omit the second summand in the first line. Hence their
monic joint wave with eigenvalues $e_1,e_2$ is $e_2^n W_d$, where
\begin{equation}\label{eq:ers-lattice-monic-recurrence}
 W_0=1,\qquad W_1=e_1,\qquad
 W_{d+1}=e_1 W_d-u_d e_2 W_{d-1}\quad(d\ge1).
\end{equation}
The wave for the original lattice operators is $g_{m,n}e_2^nW_d$.
This determines all values from the vacuum by the central shift and
the first equation. This is the two-variable eRS Pieri recurrence of
Mironov, Morozov and Zenkevich. In their notation $u_d=\psi((tQ^d)^{-1})$
by theta inversion \cite[(32), (41), (46)]{QUpMMZ}. Their Pieri rules
for $e_1$ and $e_2$ with vacuum $1$ give precisely $e_2^n W_d$
in two variables at $p=\omega$.

\begin{proposition}\label{prop:ers-label-transform}
On the dominant two-particle lattice there is an explicit invertible
triangular transform from the spectral operators of
\eqref{eq:mirror-ers-lattice-observable} and the central shift to
the two ordinary eRS operators in the gauge
\eqref{eq:ers-lattice-two-shifts}. For $p=\omega$ it is the identity
at the trigonometric limit. At generic elliptic coupling it sends
the diagonal KS eigenvalue current to a nondiagonal matrix on the
partition labels.
\end{proposition}
\begin{proof}
Use the monic $P_{(d)}$ of Proposition~\ref{prop:dual-rs-one-row}.
In each degree define the coefficients of the transform by
\[
 W_d=\sum_{j=0}^{\lfloor d/2\rfloor} C_{d,j}\,e_2^j P_{(d-2j)} .
\]
These basis polynomials have distinct leading partitions. The
recurrence \eqref{eq:ers-lattice-monic-recurrence} gives $C_{d,0}=1$
and gives the following recursion in the $A_{d,j}$ of
\eqref{eq:mirror-ers-lattice-observable}.
\begin{equation}\label{eq:ers-partition-mixing}
 C_{d+1,k}=\sum_{j=0}^{\min(k,\lfloor d/2\rfloor)}
       C_{d,j}A_{d-2j,k-j}-u_d C_{d-1,k-1}.
\end{equation}
Start with $C_{0,0}=C_{1,0}=1$ and take entries outside their indicated
ranges to be zero. On a function of the labels, the transform sends
$f(m,n)$ to $\sum_j C_{d,j}f(m-j,n+j)$. Each off-diagonal term
decreases the gap by at least two, so the inverse also has finite rows.
Multiplication by $e_1$ on the column of KS waves gives
\eqref{eq:mirror-ers-lattice-observable}. On the transformed column
it gives the first line of \eqref{eq:ers-lattice-two-shifts}. Equality
of the coefficients in the KS basis proves on all functions of the labels that
$(g^{-1}\mathsf D_1 g)C$ is $C$ times the operator
\eqref{eq:mirror-ers-lattice-observable}. The transform commutes with the central
shift because its coefficients depend only on $d$. At $p=\omega=0$ the
rank-two Macdonald Pieri rule gives the recurrence
\eqref{eq:ers-lattice-monic-recurrence} for $P_{(d)}$, hence $W_d=P_{(d)}$.

To see the action of the specified pencil, put
$\kappa_\lambda(v)=d_\lambda(v)/[v^0]d_\lambda(v)$ and use
$D_0^{-1}D(v)$ in the convention of \eqref{eq:dual-ers-partition-pencil}.
The inverse exists formally on each degree because $D_0$ is the identity
at $\omega=0$. In the transformed column the eigenvalue matrix is
$C\,\operatorname{diag}(\kappa_\lambda(v))\,C^{-1}$.
Already $W_2=P_{(2)}+C_{2,1}e_2$, with
\[
 C_{2,1}=2-u_1-\frac{\Theta_\omega(t)\Theta_\omega(Q^2)}
                            {\Theta_\omega(Q)\Theta_\omega(tQ)} .
\]
At $p=\omega$ its coefficient of $\omega$ is
$(Q-t)^2(Q-1)(t-1)(Qt+1)/(Q^2t^2)$, as follows either by expanding
the three theta quotients or from \eqref{eq:mirror-dell-degree-two}.
Thus
\[
 D_0^{-1}D(v)W_2
 =\kappa_{(2,0)}(v)W_2+
   C_{2,1}\bigl(\kappa_{(1,1)}(v)-\kappa_{(2,0)}(v)\bigr)e_2 .
\]
The two currents differ already in the trigonometric limit at generic
$Q,t$. This proves the nondiagonality.
\end{proof}

There is an equivalent scalar statement if one changes the dual
operator acting on the $x$ variables. On each homogeneous degree
define the linear map $U$ by
\[
 U\bigl(e_2^nP_{(m-n)}\bigr)=e_2^nW_{m-n}\qquad (m\ge n\ge0).
\]
It is invertible by triangularity and extends by determinant twists
to symmetric Laurent polynomials. The wave $g_{m,n}e_2^nW_{m-n}$
then solves the two ordinary lattice eRS equations and is a scalar
eigenvector of $U(D_0^{-1}D(v))U^{-1}$ with eigenvalue
$\kappa_{(m,n)}(v)$. On the same waves the original KS operator acts
by the matrix exhibited above. Thus the finite-variable dual can be specified on symmetric
polynomials by its action on an explicit basis. This gives its spectral
action in each degree. A formula in terms of shifts of $x_1,x_2$ on a
common analytic domain would require more. The stable
Schur-dual construction of \cite{QUpMMZ,QUpMM} uses the Hall pairing
before specialization to finitely many variables. No identification
of these linear maps is needed for the intertwining identities.

%% file: sections/mirror-ers-chamber-test.tex
\subsubsection{The KS wave at a generic spectral character}
\label{sec:ers-generic-character-test}
One can solve the rank-two KS equation without imposing any partition
boundary, and then test the electric equation on the resulting wave.
The chamber expansion is the two-variable elliptic Noumi-Shiraishi
series discussed in \cite{QUpMMZ,EllipticTriad}. We derive its
coefficients directly from the zero of the specified KS current.
Write $y=x_2/x_1$, $u=s_1/(t s_2)$, $Q=q_{\rm s}$, and
$\Theta=\Theta_\omega$. Choose logarithms with
$Q^{\alpha_1}=s_1/t$ and $Q^{\alpha_2}=s_2$, so that shifting $s_i$
by $Q$ adds one to $\alpha_i$. Work in the chamber $y=0$ with generic
spectral characters and parameters. In particular, all the theta
denominators below are nonzero. The prescribed spectral current is
$d_s(v)=\Theta(vs_1)\Theta(vs_2)$.

In this chamber the KS pencil has the unique solution with the
given exponents and leading coefficient one,
\begin{equation}\label{eq:ers-generic-character-wave}
 \Psi_s(x)=x_1^{\alpha_1}x_2^{\alpha_2}\sum_{k\ge0} C_k(u)y^k,
 \qquad
 C_k(u)=b_k\prod_{j=0}^{k-1}
       \frac{\Theta(uQ^{-j})}{\Theta(tuQ^{-j-1})}.
\end{equation}
Here $b_k$ is the product in Proposition~\ref{prop:dual-rs-one-row}.
The series is formal in $y$. To derive it, set $v=1/s_2$ in the
pencil, multiply the alternant \eqref{eq:qup-alternant} by $1-y$,
and equate coefficients after removing $x_1^{\alpha_1}x_2^{\alpha_2}$.
The zero $d_s(1/s_2)=0$ gives, for $k\ge1$,
\[
 C_k(u)\Theta(tuQ^{-k})\Theta(Q^k)
 =C_{k-1}(u)\Theta(uQ^{1-k})\Theta(tQ^{k-1}).
\]
Conversely, each coefficient of the alternating numerator, before
setting $v=1/s_2$, is a degree-two theta section in $v$ with the same
multiplier as $d_s(v)$. Vanishing at $1/s_2$ leaves a one-dimensional
space spanned by $d_s(v)$. Thus every coefficient is proportional to
$d_s(v)$. Taking the constant Fourier mode in $v$ gives the full pencil.
At $u=Q^d$, $d\ge0$, the numerator truncates the series after $y^d$
and $C_k(Q^d)=b_k b_{d-k}/b_d$ for $0\le k\le d$.

\begin{proposition}\label{prop:ers-generic-character-test}
For generic $Q,t$ and formal nonzero $\omega$, no nonzero scalar
normalization depending meromorphically on $s$ turns
\eqref{eq:ers-generic-character-wave} into an eigenfunction of the
first ordinary eRS operator in $s$ with eigenvalue depending only on $x$.
This holds in particular at $p=\omega$.
\end{proposition}
\begin{proof}
Absorb the ratios of the proposed scalar normalization into the
two shift coefficients of the ordinary eRS operator. Call the
coefficients $a(s),b(s)$. A shift of $s_1$ gives a factor $x_1$ and
replaces $u$ by $Qu$. A shift of $s_2$ gives $x_2$ and replaces $u$
by $u/Q$. After division by $x_1$, the proposed eigenvalue must have
a power series $g_0+g_1y+g_2y^2+\cdots$ independent of $s$.
Comparison through first order gives
\[
 a(s)=g_0\ne0,\qquad
 b(s)=g_1+g_0\big(C_1(u)-C_1(Qu)\big).
\]
At second order one obtains
\begin{align}
 g_2&=g_0 A(u)+g_1 B(u),\label{eq:ers-character-minor}\\
 A(u)&=C_2(Qu)-C_2(u)
       +\big(C_1(u)-C_1(Qu)\big)C_1(u/Q),\qquad
 B(u)=C_1(u/Q)-C_1(u).\notag
\end{align}
If this identity held on an open set of characters, the determinant
with rows $(1,A(u),B(u))$ would vanish for every three regular values
of $u$. For $u=2,3,4$ in this order, at $Q=2/3$ and $t=3/5$,
substitution from \eqref{eq:ers-generic-character-wave} gives
\[
 [\omega]\det\!\begin{bmatrix}
  1&A(2)&B(2)\\1&A(3)&B(3)\\1&A(4)&B(4)
 \end{bmatrix}=-\frac{27295}{90754092}.
\]
This uses $\Theta(z)=1-z+\omega(z^2-z^{-1})+O(\omega^2)$.
The coefficient is rational in $Q,t$ at fixed $u$, so the exhibited
value proves generic nonvanishing. The test allowed arbitrary shift
coefficients $a(s),b(s)$ with $a(s)\ne0$. In particular it applies to
the coefficients of ordinary eRS for any regular electric elliptic
parameter.
\end{proof}

No values of the wave on a partition wall enter this calculation.
For fixed generic $0<|\omega|<1$ one can also determine the other
possible leading characters. If $x_1^{\beta_1}x_2^{\beta_2}$ is a
leading monomial, the constant term in $y$ of the pencil requires
$\Theta(vtQ^{\beta_1})\Theta(vQ^{\beta_2})$ to be proportional to
$d_s(v)$. Equality of the zero divisors on the elliptic curve, followed
by equality of the multipliers under $v\mapsto\omega v$, gives
\[
 (tQ^{\beta_1},Q^{\beta_2})
   =(\omega^n s_{\pi(1)},\omega^{-n}s_{\pi(2)}),
 \qquad n\in\mathbb Z,\quad\pi\in S_2 .
\]
On any fixed branch of the logarithms the preceding recurrence now
applies with these translated, permuted characters. Their ratio
still varies on an open set, so \eqref{eq:ers-character-minor}
excludes every such branch for generic parameters. Here the
nonzero first elliptic coefficient proves that the exact meromorphic
determinant is nonzero generically. The result extends to a finite
sum of branches with scalar coefficients in $s$ if their exponents
of $y$ are distinct modulo integers and the electric eigenvalue
divided by $x_1$ has a Laurent expansion in integral powers of $y$
with finite principal part. Each shift preserves the corresponding
exponent modulo integers, so the electric equation holds separately
in every nonzero component. The proof does not address a kernel
with different asymptotic behavior or a transform acting on the
spectral current as well.

There is a spectral difference operator on continuous characters for
which \eqref{eq:ers-generic-character-wave} does have electric
eigenvalue $x_1+x_2$. Its shifts extend those of
\eqref{eq:mirror-ers-lattice-observable}. Put $C_{-1}=0$ and define
\begin{align}
 A_j(u)&=C_j(u)+C_{j-1}(u)
       -\sum_{i=0}^{j-1} A_i(u)C_{j-i}(Q^{1-2i}u),
 \qquad j\ge0,\notag\\
 (x_1+x_2)\Psi_s(x)&=
 \sum_{j\ge0} A_j(u)\Psi_{(Q^{1-j}s_1,Q^j s_2)}(x).
 \label{eq:ers-character-shifts}
\end{align}
Indeed the shifted leading character acquires $x_1y^j$, so comparison
at order $y^j$ gives precisely the recursion. Each coefficient of the
wave receives only finitely many terms. The simultaneous shift of
both $s_i$ has eigenvalue $x_1x_2$ and commutes with these shifts
because it preserves $u$. On $u=Q^d$ the finite polynomial identity
\eqref{eq:mirror-ers-lattice-observable} and triangularity imply
$A_j(Q^d)=0$ for $j>\lfloor(d+1)/2\rfloor$. For generic $u$ the shift
$j=2$ is already necessary, as is seen by specialization to $u=Q^3$
in \eqref{eq:ers-mirror-forbidden-wave}. Equation
\eqref{eq:ers-character-shifts} gives a formal spectral action on the
wave. Convergence as an operator on a space of meromorphic functions
of $s$ is an additional analytic question.

%% file: sections/mirror-ers-chamber-rank.tex
\begin{corollary}\label{cor:ers-ordinary-chamber-rank}
Let $N\ge2$, let $s_i=t^{N-i}Q^{\alpha_i}$ be generic, and prescribe
the KS spectral current $\prod_i\Theta_\omega(vs_i)$. Suppose a wave
has leading character $x^\alpha=\prod_i x_i^{\alpha_i}$ times a
nonzero scalar depending on $s$, and after division by that leading
term is a formal power series with constant term one in
$y_j=x_{j+1}/x_j$, $1\le j<N$. At generic $Q,t$ and formal nonzero
$\omega$ such a wave cannot satisfy both the KS pencil and the first
ordinary eRS equation with an eigenvalue depending only on $x$.
\end{corollary}
\begin{proof}
Keep $y_1$ and set $y_2=\cdots=y_{N-1}=0$ in the power series.
All the $Q$-shifts preserve this specialization. In a term of the KS
current indexed by $(n_1,\ldots,n_N)$, a pair $i<j$ contributes
\[
 \frac{t^{n_i}-t^{n_j}x_j/x_i}{1-x_j/x_i}.
\]
Except for $(i,j)=(1,2)$, this restricts to $t^{n_i}$. Summing over
the last $N-2$ shifts therefore contributes
$\prod_{i=3}^N\Theta_\omega(vs_i)$. What remains, after the character
has been removed, is the rank-two current at $t^{N-2}v$ for the
characters $Q^{\alpha_1},Q^{\alpha_2}$. To cancel the common factor,
write the pencil as the assertion that the current applied to the wave,
divided by its scalar spectral current, is independent of $v$.
The restricted series must then be the unique rank-two series
\eqref{eq:ers-generic-character-wave}, with
$u=Q^{\alpha_1-\alpha_2}=s_1/(ts_2)$.

In the electric equation, a shift of $s_i$ adds one to $\alpha_i$.
After removing $x^\alpha x_1$, each shifted term carries
$x_i/x_1=y_1\cdots y_{i-1}$, interpreted as one for $i=1$. Only
the first two terms survive the specialization. The eigenvalue divided
by $x_1$ has a power series there because the normalized unshifted
series has constant term one. Thus its first three coefficients must
satisfy \eqref{eq:ers-character-minor} as $s_1$ varies, with the
other characters fixed. Proposition~\ref{prop:ers-generic-character-test}
rules this out even with arbitrary scalar coefficients for the two
surviving shifts.
\end{proof}
The reduction uses only one adjacent pair of particles. In particular,
it requires neither a construction of the higher-rank chamber wave
nor the all-partition polynomial assertion for the KS pencil.

%% file: sections/mirror-ers-shifted-transform.tex
\subsubsection{The transform at a generic spectral character}
\label{sec:ers-shifted-transform}
The partition wall provided an initial value for
\eqref{eq:ers-lattice-monic-recurrence}. Away from the wall we can
specify the initial values on a single ratio $u=u_0$ instead. Keep
the notation of \eqref{eq:ers-generic-character-wave} and let $T_i$
multiply $s_i$ by $Q$. First work on a shifted integral lattice on
which $u$ ranges over $u_0Q^{\mathbb Z}$. Choose it to avoid the
zeros of the theta denominators and leading gauge factors at every
shift. Put
\[
 a(u)=\frac{\Theta_p(t^2u)}{\Theta_p(tu)},\qquad
 U_{\rm el}(u)=\frac{\Theta_p(t^2u/Q)\Theta_p(u)}
                     {\Theta_p(tu/Q)\Theta_p(tu)} .
\]
The second coefficient of the raw electric operator is
$t\Theta_p(u)/\Theta_p(tu)$. Taking a nonzero $G$ with
$G(Qu)=G(u)/a(u)$ gives the gauge $g(s)=t^{-\alpha_2}G(u)$ on the
chosen lifts. The two gauged electric operators become
$T_1+U_{\rm el}(u)T_2$ and $T_1T_2$, as in
\eqref{eq:ers-lattice-two-shifts}.

To obtain a wave with eigenvalues $e_1,e_2$, write it in this gauge as
$W_s=x_1^{\alpha_1}x_2^{\alpha_2}\sum_{k\ge0}w_k(u)y^k$. Start
with $w_0=1$. The first equation is equivalent at each $k\ge1$ to
\begin{equation}\label{eq:ers-shifted-wave}
 w_k(Qu)-w_k(u)=w_{k-1}(u)-U_{\rm el}(u)w_{k-1}(u/Q).
\end{equation}
Once $w_k(u_0)$ is chosen, finite sums along the orbit determine
$w_k$ in both directions. For instance one may prescribe
$w_k(u_0)=C_k(u_0)$ from the KS wave. The second electric equation
holds since $T_1T_2$ preserves $u$ and multiplies the leading
character by $e_2$.

Put $R=T_1^{-1}T_2$. The operator $R^j$ on the KS wave multiplies
its leading character by $y^j$ and replaces $u$ by $Q^{-2j}u$.
Consequently there is a unique series of shifts $S$ with constant
term one taking $\Psi_s$ of \eqref{eq:ers-generic-character-wave}
to $W_s$. Its coefficients are
\begin{equation}\label{eq:ers-shifted-transform}
 S=\sum_{j\ge0} S_j(u)R^j,\qquad S_0=1,\qquad
 S_k(u)=w_k(u)-\sum_{j=0}^{k-1}S_j(u)C_{k-j}(Q^{-2j}u)
 \quad(k\ge1).
\end{equation}
Both $S$ and its triangular inverse act coefficient by coefficient in
$y$. If $L$ denotes the shift operator on the right of
\eqref{eq:ers-character-shifts}, then
\[
 (T_1+U_{\rm el}(u)T_2)S=SL,\qquad (T_1T_2)S=S(T_1T_2).
\]
Indeed the two sides of the first identity agree on $\Psi_s$ by
\eqref{eq:ers-shifted-wave}. Their difference is a sum of shifts
$T_1R^j$ with coefficients depending on $u$. The least $j$ with a
nonzero coefficient would give an uncanceled leading term of order
$y^j$ after removal of $x_1^{\alpha_1+1}x_2^{\alpha_2}$. This proves
the identity of formal operators. The second identity follows from
invariance of $u$ under simultaneous shifts.

Write $\kappa_s(v)=d_s(v)/[v^0]d_s(v)$ and assume the normalizing
constant modes are nonzero on the shifted orbit. On the transformed
column $W_s$ the normalized KS pencil acts by
$S\,\kappa_s(v)\,S^{-1}$, with $\kappa_s(v)$ acting by multiplication.
The coefficient of $R$ is
$S_1(u)(\kappa_{(Q^{-1}s_1,Qs_2)}(v)-\kappa_s(v))$. This is already
nonzero generically as a function on the lattice. Indeed the increment
of $S_1=w_1-C_1$ is fixed by \eqref{eq:ers-shifted-wave}, independently
of the initial value. At $u=Q$ that increment is the degree-two
mixing coefficient $C_{2,1}$ in
Proposition~\ref{prop:ers-label-transform}, which is generically
nonzero at $p=\omega$. Thus the transform intertwines the two spectral
shift operators while also changing the diagonal KS spectral action.

For fixed $Q\in\mathbb C^\times$ with $|Q|\ne1$, the coefficients of the transform can be
chosen meromorphic in $u\in\mathbb C^\times$. Praagman's fundamental
matrix theorem \cite[Theorem~3]{MirrorPraagman} applies to each
equation $w(Qu)-w(u)=b(u)$ with meromorphic $b$. In the system with
matrix $\left(\begin{smallmatrix}1&b\\0&1\end{smallmatrix}\right)$,
take a column of a meromorphic fundamental matrix with nonzero second
entry. That entry is $Q$-periodic and the first divided by the second
solves the scalar equation. Starting at $w_0=1$ gives meromorphic
choices at each order. The rank-one case of the same theorem supplies
$G$. Values on an orbit require avoiding poles of the chosen
coefficients. The choices are noncanonical because at each stage one
can add a meromorphic $Q$-periodic function. This proves meromorphicity
coefficient by coefficient in the chamber variable. Convergence in
$y$, global Bloch conditions for the wave and an analytic kernel for
the original scalar pair remain separate questions.

%% file: sections/parabolic-mirror.tex
\subsubsection{The reduced spectral groups at the two boundaries}\label{sec:surface-mirror}
On the ruled normalization let $d$ be the covering degree and
$m$ the length of each boundary framing. The divisor of the
fiber coordinate compares the two framings as in \cite[Lemma~2]{Pen}.
At oval~3 the difference of the zero and pole divisors on the
base is $[0]-[N\eta]$. At oval~2 the $N$ points $s_i$ at zero
are paired with $s_i+\eta$ at infinity. The class difference is
again $-N\eta$. In both cases $dm=N$. For $(d,m)=(1,N)$ the
framing is generically a direct sum of skyscraper sheaves at
distinct points. A spin framing concentrated at one point has
different support. The exchange of $d$ and $m$ by itself therefore
does not construct a spin dual.

There is a further distinction between the ruled surface and the
glued surface. On the smooth ruled surface the two sections form an
anticanonical divisor. On the locus of stable sheaves with smooth
support meeting this divisor transversely, fixing the intersection
gives the Poisson leaves of \cite{BG}. At oval~2 these intersection
points vary with the Hamiltonians. Gluing the sections retains their
conjugate variables in the line identifications of~\eqref{par:gdef}.

The intrinsic picture can be summarized by the normalization sequence for the line on a nodal support. With $m$ pairs identified, the generalized Jacobian fits into
\[
 1\longrightarrow(\mathbb C^\times)^m\longrightarrow
 \operatorname{Pic}^0(C)\longrightarrow\operatorname{Jac}(\widetilde C)\longrightarrow1.
\]
One chooses the line on the normalization and an identification of its two fibers at each pair. The ambient flat line changes the identifications simultaneously and tensors the line on the normalization by a pullback from the elliptic base. The Abelian and multiplicative contributions to the reduction are therefore complementary.

\begin{center}
\small
\begin{tabular}{@{}p{2.1in}p{1.80in}p{2.22in}@{}}
\toprule
 & \textbf{Oval 3, $\omega\to0$} & \textbf{Oval 2, $p\to0$}\\
\midrule
Normalized support & Degree-$N$ cover & Elliptic graph\\
Genus before gluing & $N$ & $1$\\
Pairs identified & $1$ & $N$\\
Arithmetic genus & $N+1$ & $N+1$\\
Reduced line data & Prym up to isogeny & $(\mathbb C^\times)^{N-1}$\\
Base coordinates & $H_1,\ldots,H_{N-1}$ & $s_1,\ldots,s_{N-1}$\\
Conjugate variables & Abel integrals & Relative line gluings\\
Lifts of regular $B$ & $N^2$ & $N$ in the fixed chart\\
Oper reconstruction & Ordered Abel divisor & Consecutive shifted rows\\
\bottomrule
\end{tabular}
\end{center}

Here the lifts refer to one distinguished particle and unordered
remaining particles in the regular image
(Sections~\ref{par:glueform} and~\ref{sec:ers-prym}). For two particles the
reduced groups are a multiplicative group and an elliptic curve up
to isogeny. This difference persists for every $N\ge2$.

\begin{corollary}\label{cor:par-nobir}
A mirror map cannot be a fiberwise birational identification of
these two reduced Picard quotients on the regular nodal locus.
\end{corollary}
\begin{proof}
Fix origins in the two torsors. Every rational map from the torus
to the Abelian quotient is constant. Indeed, on a general coordinate
line it extends by properness to $\mathbb P^1$. Invariant differentials
span the cotangent bundle of the target and pull back to zero.
Varying the coordinate line proves the assertion.
\end{proof}
This argument concerns the reduced groups. It allows a change of
Hamiltonian base and observables, and gives no obstruction to an
integral transforms of wave functions or to a comparison that
keeps additional marking data.

%% file: sections/mirror-ecm-stationarity.tex
\subsubsection{The two-particle wave at fixed elliptic parameter}
\label{sec:mirror-ecm-stationarity}
Take the wave of Theorem~\ref{thm:oval-four-joint-wave} and put
$k=g/h$, $m=k-1$, $x=a_1-a_2$ and $s=c_1-c_2$. Remove the center
factor $\exp[-(a_1+a_2)(c_1+c_2)/2]$. With $T(x)=x b(x)$ as in
Section~\ref{sec:oval-four-joint-wave}, $T$ is odd, $T'(0)=1$, and the
remaining wave is $I(x,s)/I(x,0)$, where
\begin{equation}\label{eq:mirror-ecm-relative-integral}
 I(x,s)=\int_0^x [T(v)T(x-v)]^m e^{s(v-x/2)}\,dv .
\end{equation}
The powers use the branch of \eqref{eq:oval-four-branch-tilt} continued
from $\omega=0$. For a fixed bound $M$ on the label span and
$|\omega|$ sufficiently small for that bound, this branch is defined
throughout every interlacing array and $F_N(A;0)\ne0$, as in
Section~\ref{sec:oval-four-joint-wave}. In rank two this gives
$I(x,0)\ne0$ for $0<x<M$.
A scalar gauge for the family is a nonvanishing multiplier in the
labels, independent of $c$. It may depend on $h,k,\omega$.
A factor depending only on $c$ has no effect on a label equation.

\begin{proposition}\label{prop:mirror-ecm-stationary-two}
Fix $h>0$, $k>0$ with $k\ne1$, and $M>0$. For all sufficiently
small nonzero $|\omega|$, depending on $h,k,M$, no nonempty open
subinterval of $0<x=a_1-a_2<M$ admits a scalar gauge turning the
relative wave into a family of eigenfunctions of $-\partial_x^2+V(x)$
with energy depending only on $s$.
In particular this fails for the stationary elliptic Calogero-Moser
Hamiltonian, for any choice of its additive energy constant.
\end{proposition}

\begin{proof}
Absorb $I(x,0)$ into the multiplier and write the candidate as
$G(x)I(x,s)$. It suffices to allow any twice differentiable
nonvanishing $G$. The wave is entire in $s$. Eliminating the energy
between two fixed values of $x$ extends the putative equation from any
open set of spectral parameters to the large positive $s$ used below.

Put $L=T'/T$. At $s\to+\infty$ only the endpoint $v=x$ contributes
to algebraic orders after removing $e^{sx/2}$. Set $u=x-v$ and
expand $T(u)/u$ and $T(x-u)$ at $u=0$. Integrating $u^{k-1+j}e^{-su}$
gives $\Gamma(k+j)s^{-k-j}$. Hence
\begin{align*}
 \log I(x,s)&=sx/2-k\log s+\log\Gamma(k)+m\log T(x)
                  +f_1(x)/s+f_2(x)/s^2+O(s^{-3}),\\
 f_1&=-km L,\qquad
 f_2=\tfrac12 k(k+1)m L'+\tfrac12 km^2 L^2+\mathrm{const}.
\end{align*}
This expansion and its first two $x$ derivatives are uniform on
compact regular subintervals. One may fix a cutoff near $u=0$ and,
at the other endpoint, use $v$ as the coordinate there. Its integral
and its derivatives are exponentially smaller.

In $(GI)''/(GI)-V$ the coefficient of $s$ is
$(\log(GT^m))'$. It must be a constant $d$, so
$G$ is proportional to $e^{dx}T^{-m}$. The term of order one forces
$V=-km L'+\mathrm{const}$. This is precisely the ordinary Lam\'e
potential up to a constant, since $-L'$ differs from $\wp$ on the
label lattice by a constant. The next coefficient must also be
independent of $x$. It is
\begin{equation}\label{eq:mirror-ecm-relative-obstruction}
 f_2'+2d f_1'+f_1''
 =\frac{k m^2}{2}\left(\frac{T''}{T}\right)'-2d k m L'.
\end{equation}
Here $T''/T$ is even and regular at zero, whereas
$L'(x)=-x^{-2}+O(1)$. Only the meromorphic identity
\eqref{eq:mirror-ecm-relative-obstruction} for these theta quotients
needs to be continued to zero, where its double pole forces $d=0$. Oddness then forces $(T''/T)'=0$. This is impossible on the
elliptic curve. Indeed, $P=-\log(\omega)/h$ satisfies
$T(x+P)=\mathrm{const}\, e^{hx}T(x)$ by theta quasiperiodicity.
Translation by $P$ adds $2hL+h^2$ to $T''/T$, and $L$ has a pole.
\end{proof}

One can see when the failure first occurs. The theta product gives
\[
 T(x)=\frac{2}{h}\sinh(hx/2)
     \bigl[1-2\omega(\cosh(hx)-1)+O(\omega^2)\bigr].
\]
With $d=0$, the obstruction \eqref{eq:mirror-ecm-relative-obstruction}
is $-2k(k-1)^2 h^3\omega\sinh(hx)+O(\omega^2)$.
Thus a fixed-parameter comparison succeeds at the trigonometric
boundary and fails already at first elliptic order for an interacting
pair. The following calculation identifies the differential equation
that the same wave does satisfy.

%% file: sections/mirror-ecm-rank-descent.tex
\paragraph{The stationary obstruction in higher rank.}
\begin{corollary}\label{cor:mirror-ecm-stationary-rank}
Fix $N\ge2$, $h>0$, $k>0$ with $k\ne1$, and $M>0$. For
$0<|\omega|$ sufficiently small depending on $N,h,k,M$, consider
strictly ordered real labels with $a_1-a_N<M$. On no nonempty open
subset of this chamber does a nonvanishing scalar factor depending
only on the labels turn $\Phi_A(c)$ into a family of eigenfunctions
of the ordinary eCM energy operator in $A$. In fact, the conclusion holds for any local
Schr\"odinger operator with the same flat kinetic energy and a scalar
potential independent of $c$. It also holds after removing the center
of mass.
\end{corollary}

\begin{proof}
We show that a stationary equation in $r$ labels would give one in
$r-1$ labels. Use $\Psi_r(A;c)=|\Delta(A)|^kF_r(A;c)$ from
Theorem~\ref{thm:mirror-ecm-heat}. Its ratio to $\Phi_A(c)$ is
independent of $c$. Work on a product neighborhood inside the alleged
open subset. Every child row, including the corner
$A'=(a_1,\ldots,a_{r-1})$, has span less than $M$. The same branch
and nonvanishing normalizers therefore apply at each descent.
Take $c=(z,c')$ with $z\to+\infty$
and $c'$ fixed. The minimum of $|A|-|B|$ is $a_r$, attained at the
upper corner $B=A'$. With $\delta_i=a_i-b_i$ the phase relative to
this minimum is $z\sum_i\delta_i$. In the recursion for $\Psi_r$ the
factor multiplying $\Psi_{r-1}$, apart from the exponential and the
constant $\Gamma(rk)/\Gamma(k)^r$, is
\[
 \prod_{i=1}^{r-1}\delta_i^{k-1}
 \left(1-(k-1)\sum_{i<r}L(a_i-a_r)\delta_i
                      +O(|\delta|^2)\right).
\]
Indeed $T(\delta)=\delta+O(\delta^3)$. In the coefficient of
$\delta_i$, the pair factors involving $a_j$, $j<r$, $j\ne i$,
cancel between the mixed and child products of theta functions.
The sole remaining factor involves $a_r$. Taylor expansion of
$\Psi_{r-1}(A'-\delta;c')$ and integration against
$e^{-z\sum\delta_i}\prod_i\delta_i^{k-1}$ give
\begin{align*}
 \Psi_r(A;z,c') &=
 \frac{\Gamma(rk)}{\Gamma(k)} e^{-za_r}z^{-(r-1)k}
 \left(G+\frac{B_1}{z}+O(z^{-2})\right),\qquad
 G=\Psi_{r-1}(A';c'),\\
 B_1&=-k\sum_{i<r}\left(\partial_{a_i}G+
                     (k-1)L(a_i-a_r)G\right).
\end{align*}

The expansion inside the parentheses holds with two label derivatives
on compact subsets of this neighborhood. Near the corner all omitted
factors are smooth and the Laplace moments bound the Taylor remainder.
For the complementary region, divide the full interlacing array into
cells by ordering all its entries. In each interval between consecutive
top entries, use fractions of that interval as integration coordinates.
Every ordered difference is then a nonnegative linear combination of
top gaps. Its logarithmic derivatives with respect to these gaps are
bounded on compact subsets. The divided factor $T(s)/s$ is smooth
and nonzero there for the elliptic parameters under consideration.
Consequently the absolute values of the differentiated integrands
are bounded by the integrable interlacing density times a polynomial
in $z$. Away from the upper corner the exponential still gives
exponential decay after $e^{-za_r}$ is removed. This argument also
gives smooth dependence of the child integral at strict rows.

Suppose that some scalar factor $P(A)$ gives
\[
 \left(-\tfrac12\sum_{i=1}^r\partial_{a_i}^2+V(A)\right)
       (P \Psi_r)=E(z,c')P \Psi_r .
\]
The quotient of the left side by $P \Psi_r$ has leading terms
$-z^2/2+z\,\partial_{a_r}\log P$. It follows by comparison at two
sets of labels that $\partial_{a_r}\log P$ is constant in $A$.
The next coefficient receives the term
\[
 \partial_{a_r}(B_1/G)=k(k-1)\sum_{i<r}L'(a_i-a_r),
\]
which is independent of $c'$. Fix $a_r$ and set $P_*(A')=P(A',a_r)$.
The constant coefficient of the quotient is therefore
\[
 \frac{-\tfrac12\sum_{i<r}\partial_{a_i}^2(P_* G)}{P_* G}
 +V(A)-\frac{\partial_{a_r}^2P}{2P}
 + k(k-1)\sum_{i<r}L'(a_i-a_r).
\]
It too is independent of the labels. The last three terms are a
potential in $A'$ independent of $c'$. This gives the required
stationary equation for $\Psi_{r-1}$ and hence for the lower-rank
family up to a scalar factor. The quotients can first be taken near
$c'=0$, where the child wave is nonzero. Cross multiplication and
analyticity in $c'$ then give the identity for the family. The same
observation justifies using large real $z$ if the original identities
were stated only on an open set of $c$.

A center constraint does not avoid descent. Translation of all the
labels or all the $c_i$ in the integral separates the factor
$\exp(-r\bar a\bar c)$, with bars denoting averages. A stationary
equation for centered variables therefore lifts to the full variables
with gauge and potential constant in the center direction and a
scalar center energy. Conversely, at rank two take centered $c$ and
fix $\bar a$. The center derivative on the proposed scalar factor
contributes only a potential independent of $c$. The remaining
one-variable equation contradicts
Proposition~\ref{prop:mirror-ecm-stationary-two}.
\end{proof}

%% file: sections/rep-miki.tex
\subsection{Miki rotation and the two Ruijsenaars modules}\label{rep:mirror}
\begingroup
\newcommand{\Ad}{\operatorname{Ad}}
\newcommand{\C}{\mathbb C}
\newcommand{\Z}{\mathbb Z}
\newcommand{\K}{\mathbb K}
\newcommand{\D}{\mathsf D}
\newcommand{\Hh}{\mathcal H}
\newcommand{\U}{\mathcal U}
\newcommand{\Rot}{\mathcal S}
\newcommand{\Tt}{\mathcal T}
\newcommand{\F}{\mathcal F}
The comparison of spectral equations above leaves a distinct
representation-theoretic question. Which elements of the toroidal
algebra act on the two modules after interchanging the directions
of its grading lattice? We begin with the formal modules from
Sections~\ref{rep:2} and~\ref{rep:3}. The evaluation pairing reverses
products. The Miki rotation instead preserves products and changes
the operators being compared. We compute the image of the normalized
current first and then recover the ordinary particle Hamiltonians.

We use the elliptic quantum toroidal algebra of Konno and Oshima
\cite{RepKO}. Work over $\K=\C(Q,t)$ with generic parameters, completing
in $\omega$. We compare the $p=0$ boundary of the KS system with
the $\omega=0$ boundary in a second copy of the diamond. In the
second copy rename the surviving position elliptic parameter $\omega$.
Write
\[
 \theta(u)=(u;\omega)_\infty(\omega/u;\omega)_\infty,\quad
 h_\pm(u)=\frac{\theta(t^{\pm1}u)}{\theta(u)},\quad
 R_\omega(u)=h_+(u)h_-(Qu),\quad \delta(u)=\sum_{n\in\Z}u^n .
\]
At level $(0,0)$ use $p_m=\alpha_m/c_m$ for $m\ne0$ and
$y^\pm=x^\pm/a^\pm_\omega$, where
\[
 c_m=\frac{(1-t^{-m})(1-(t/Q)^m)}m,\qquad
 a^\pm_\omega=(1-t^{\pm1})
 \frac{(\omega(t/Q)^{\pm1};\omega)_\infty(\omega t^{\mp1};\omega)_\infty}
 {(\omega;\omega)_\infty(\omega Q^{\mp1};\omega)_\infty}.
\]
\paragraph{Oval 2.}
On the monic waves $P_\mu^\omega$ of Theorem~\ref{thm:dual-all-rank-pieri} extended
by determinant twists to $\mu_1\ge\cdots\ge\mu_N$ in $\Z$, put
$V_i=t^{N-i}Q^{\mu_i}$. Use \cite[Prop.~C.1]{RepKO} with $u=t^{N-1}$.
Then $p_m$ acts by $\sum V_i^m$ and
\begin{align*}
 \rho_{2,\omega}(y^+(w))P_\mu^\omega
 &=\sum_i\delta(V_i/w)\prod_{j<i}R_\omega(V_i/V_j)P_{\mu+e_i}^\omega,\\
 \rho_{2,\omega}(y^-(w))P_\mu^\omega
 &=\sum_i\delta(V_i/(Qw))\prod_{j>i}R_\omega(V_j/V_i)P_{\mu-e_i}^\omega .
\end{align*}
\paragraph{Oval 3.}
On symmetric Laurent polynomials, $T_i$ replaces $X_i$ by $QX_i$
and $p_m$ multiplies by $\sum X_i^m$. With left actions as in
Section~\ref{rep:3},
\begin{align*}
 \rho_{3,\omega}(y^-(w))&=\sum_i\delta(X_i/w)
 \prod_{j\ne i}h_+(X_i/X_j)T_i,\\
 \rho_{3,\omega}(y^+(w))&=\sum_i\delta(X_i/(Qw))
 \prod_{j\ne i}h_-(X_i/X_j)T_i^{-1}.
\end{align*}
Thus $\rho_{3,\omega}(y^-_0)=\D_1(\omega)$, the ordinary eRS operator.
The forward shift belongs to the negative root since
$[X_i^m,T_i]=(1-Q^m)X_i^mT_i$. We use $y^\pm(w)=\sum_n y^\pm_n w^{-n}$
and the same mode convention for the trigonometric roots.

\subsubsection{A rotation and a reflection at arbitrary central charges}
Let $C=\gamma$, $K=\psi^+_0$, with $\psi^-_0=K^{-1}$.
Adjoin both central square roots. Write $a_m,X^\pm(w)$ for the
trigonometric generators in \cite[Def.~2.1]{RepKO}, and balance them by
\[
 h_m=C^{|m|/2}a_m,\qquad p_m=h_m/c_m,\qquad
 \ell^\pm(w)=\frac{X^\pm(C^{1/2}w)}{1-t^{\pm1}} .
\]
Here $p_m$ is in the trigonometric algebra. Its identification with
$\alpha_m/c_m$ under dressing will only be used at level $(0,0)$.
Use the following orientation and scaling of Miki's automorphism
\cite{RepMi}, following \cite[eqs.~(2.9)--(2.11)]{RepB}.
\begin{equation}\label{rp:miki:cycle}
 \Rot_0:\quad p_1\longmapsto\ell^-_0\longmapsto p_{-1}
 \longmapsto\ell^+_0\longmapsto p_1,\qquad
 C\mapsto K^{-1},\quad K\mapsto C.
\end{equation}
For example, in the orientation $h_1\mapsto (1-t/Q)X^+_0
\mapsto-h_{-1}\mapsto(1-Q/t)X^-_0\mapsto h_1$, take the inverse
after applying the grading rescaling $a_m\mapsto(-t/Q)^ma_m$,
$X^\pm_n\mapsto(-t)^{\pm1}(-t/Q)^nX^\pm_n$.
In the notation of \cite{RepB} take $\eta=(t/Q)^{1/2}$ for its deformation
constant $\gamma$, and $x^\pm_{\rm B}(w)=-\eta^{\pm1}X^\pm(C^{1/2}w)$.
In particular a central square root in an unbalanced generator must
itself be rotated.
The four modes in \eqref{rp:miki:cycle} and the center generate the algebra.
Bracketing with $h_{\pm1}$ recovers the root modes, and mixed
commutators recover the remaining Cartan modes recursively.

\paragraph{Reflection.}
Let $\sigma_0$ reverse products, fix $h_m,K$, invert $C$, and
exchange $\ell^+(w)$ and $\ell^-(w)$. It is an anti-involution.
Indeed, with $\kappa_m=mc_m(1-Q^m)$ the balanced relations give
\[
 [h_m,h_{-m}]=-\frac{\kappa_m}{m}(C^m-C^{-m}),\qquad
 [h_m,\ell^\pm_n]=\mp\frac{\kappa_m}{m}C^{\mp|m|/2}\ell^\pm_{n+m}.
\]
The mixed bracket is proportional to
$C^{(k-l)/2}\phi^+_{k+l}-C^{(l-k)/2}\phi^-_{k+l}$ for modes $k,l$,
where $\phi^\pm(w)=K^{\pm1}\exp(\pm\sum_{m>0}h_{\pm m}w^{\mp m})$.
Swapping $k,l$ inverts $C$ in these factors. Reversing products
interchanges the two quadratic relations by
$G^\pm(s)=-s^3G^\mp(1/s)$ in the notation of \cite{RepKO}.
The two signs from reversing a double commutator cancel in the
Serre relations. Hence $\sigma_0\Rot_0\sigma_0=\Rot_0^{-1}$ by
\eqref{rp:miki:cycle} and the central action.

\paragraph{Elliptic dressing.}
Write $F$ for the topological isomorphism from elliptic to
trigonometric DIM over $\K[[\omega]]$ of
\cite[Prop.~2.5, Thm.~2.7]{RepKO}. It fixes $C,K$. For $m>0$ and
$\omega^*=\omega C^{-2}$ it is
\[
 F(\alpha_m)=a_m,\quad F(\alpha_{-m})=\frac{1-\omega^m}{1-(\omega^*)^m}a_{-m},
 \quad F(x^+)=U_+X^+,\quad F(x^-)=X^-U_-,
\]
\[
 U_+(w)=\exp\!\left[-\sum_{m>0}
 \frac{(\omega^*)^m a_{-m}(C^{1/2}w)^m}{1-(\omega^*)^m}\right],
 \quad U_-(w)=\exp\!\left[\sum_{m>0}
 \frac{\omega^m a_m(C^{1/2}/w)^m}{1-\omega^m}\right].
\]

\subsubsection{The normalization fixed by the pairing}
The elliptic Miki construction by transport is due to
\cite[\S2.5]{RepKO}. We modify the dressing by an inner automorphism
to recover the original adjoint on the particle modules. For $m>0$ put
\[
 d_m=\frac{\omega^m}{m(1-\omega^m)},\qquad
 b_m=t^m+(Q/t)^m-1-Q^m=mc_{-m}=-mQ^m c_m .
\]
In the trigonometric algebra set
\begin{equation}\label{rp:miki:B}
 B=\exp\!\left[\sum_{m>0}\frac{d_m b_m}{2(1-Q^m)}
 \frac{p_m p_{-m}+p_{-m}p_m}{2}\right],\qquad
 \F=\Ad_{B^{-1}}\circ F .
\end{equation}
Here $\Ad_A(u)=AuA^{-1}$. The exponential is $1+O(\omega)$.
Symmetric ordering ensures $\sigma_0(B)=B$.

\begin{theorem}\label{rp:miki:universal}
On the completed algebra with both central charges the maps
\[
 \Rot_\omega=\F^{-1}\Rot_0\F,\qquad
              \sigma_\omega=\F^{-1}\sigma_0\F
\]
are an automorphism and an anti-automorphism satisfying
\[
 \Rot_\omega^4=\sigma_\omega^2=1,\qquad
 \sigma_\omega\Rot_\omega\sigma_\omega=\Rot_\omega^{-1}.
\]
They fix $\omega$. The rotation sends $(C,K)$ to $(K^{-1},C)$.
At $C=K=1$, $\sigma_\omega$ fixes all $p_m$ and exchanges
$y^+(w),y^-(w)$ exactly.
\end{theorem}
\begin{proof}
The universal relations follow by transport. To check the last claim,
work from now on at level $(0,0)$. The Cartan modes commute. Define
\begin{equation}\label{rp:miki:L}
 L(w)=\exp\!\left[-\frac12\sum_{m>0}d_m b_m
 \big(w^mp_{-m}+Q^{-m}w^{-m}p_m-1-Q^{-m}\big)\right].
\end{equation}
Then
\begin{equation}\label{rp:miki:split}
 \F(p_m)=p_m,\qquad
 \F(y^+(w))=L(w)\ell^+(w),\qquad
 \F(y^-(w))=\ell^-(w)L(w).
\end{equation}
Indeed $[p_m,\ell^\pm(w)]=\pm(Q^m-1)w^m\ell^\pm(w)$.
Moving $B$ past either root requires the substitution
$p_m\mapsto p_m+(1-Q^m)w^m$ when the Cartan factors are put on
the sides in \eqref{rp:miki:split}. Under this substitution the change in
$\log B$ is
\[
 \frac12\sum_{m>0}d_m b_m
 \big(w^mp_{-m}-Q^{-m}w^{-m}p_m+1-Q^{-m}\big).
\]
For the positive root add this to $\log U_++\log(a^+_0/a^+_\omega)$.
For the negative root subtract it from $\log U_-+\log(a^-_0/a^-_\omega)$.
The two scalar logarithms are $\sum d_m b_m Q^{-m}$ and
$\sum d_m b_m$, respectively. This gives \eqref{rp:miki:L} in both cases.
Reversing products in \eqref{rp:miki:split} now proves the claim.
\end{proof}
Theorem~\ref{rep:co-miki} computes the effect on the coproduct
at level $(0,0)$.

\subsubsection{The mirror intertwiner in arbitrary rank}
Define the following two units, with constant terms one. Here
$P_\mu^0$ is the monic Macdonald polynomial, extended to signatures.
\begin{align}
 G(X)&=\exp\!\left[\sum_{m>0}
 \frac{d_m(1-t^m)(1+(Q/t)^m)}{2(Q^m-1)}
 \sum_{i\ne j}(X_i/X_j)^m\right],\label{rp:miki:G}\\
 J_\mu&=\prod_{i<j}\prod_{d=1}^{\mu_i-\mu_j}
 \left(\frac{R_0(t^{i-j}Q^{-d})}{R_\omega(t^{i-j}Q^{-d})}\right)^{1/2}.
 \label{rp:miki:J}
\end{align}
The square roots use the branch $1+O(\omega)$. In the analytic range
$|Q|,|\omega|<1$, $G^2$ is the ratio of the elliptic and trigonometric
Ruijsenaars weights \cite[eq.~(5.63)]{QEllLNS}, up to normalization. Indeed for
$\Delta_\omega(X)=\prod_{i\ne j}\Gamma(tX_i/X_j;\omega,Q)/
\Gamma(X_i/X_j;\omega,Q)$, the product expansion gives
$\log(\Delta_\omega/\Delta_0)=2\log G$ coefficientwise.

\begin{theorem}\label{rp:miki:inter}
For every $N$, the invertible continuous map
\[
 \U_N P_\mu^\omega=\frac{P_\mu^0(X)}{J_\mu G(X)}
\]
satisfies $\U_N\rho_{2,\omega}(a)=
\rho_{3,\omega}(\Rot_\omega a)\U_N$ for every element $a$.
\end{theorem}
\begin{proof}
At $\omega=0$ one has $\rho_{2,0}=\rho_{3,0}\Rot_0$ after identifying
the polynomial variables. On $p_{\pm1}$ this is the Macdonald
eigenvalue equation and its inverse-shift version. On $\ell^\pm_0$
it is the Pieri rule for multiplication by $\sum X_i^{\pm1}$.
These four elements suffice.

Write $J P_\mu^0=J_\mu P_\mu^\omega$. We claim
\begin{equation}\label{rp:miki:gauges}
 \rho_{2,\omega}\F^{-1}=\Ad_J\rho_{2,0},\qquad
 \rho_{3,\omega}\F^{-1}=\Ad_{G^{-1}}\rho_{3,0}.
\end{equation}
On oval 2 write $r(s)=R_\omega(s)/R_0(s)$, taking the canceled ratio
at a wall. Then
$\log r(s)=-\sum_{m>0}d_m b_m(s^m+Q^{-m}s^{-m})$.
For an allowed upward move \eqref{rp:miki:split} evaluates $L^{-1}$ at the
new weight and $w=V_i$. The ratio to the trigonometric coefficient is
\[
 \prod_{j<i}r(V_i/V_j)^{1/2}
 \prod_{j>i}r(V_i/V_j)^{-1/2}=J_{\mu+e_i}/J_\mu
\]
by $r(s)=r(1/(Qs))$. The reverse edge gives the reciprocal.

On oval 3 the forward root evaluates $L^{-1}$ at $Q_iX$ and $w=X_i$,
where $Q_i$ multiplies the $i$th coordinate by $Q$. For each
$s=X_i/X_j$ the logarithm of the ratio to the trigonometric coefficient is
\[
 \sum_{m>0}\frac{d_m}{2}(1-t^m)(1+(Q/t)^m)
 (s^m-Q^{-m}s^{-m}).
\]
The sum over $j\ne i$ is $\log(G(Q_iX)/G(X))$. The inverse shift evaluates
$L^{-1}$ at $X$ and $w=X_i/Q$, yielding $G(Q_i^{-1}X)/G(X)$.
Both Cartan statements follow immediately. Apply \eqref{rp:miki:gauges} and
the trigonometric identification to $\U_N=G^{-1}J^{-1}$.
\end{proof}

\subsubsection{What the rotation does to the KS current}
\paragraph{A symmetric kernel.}
Recall the nondegenerate pairing from Section~\ref{rep:3},
\[
 \langle P_\mu^\omega,f\rangle_\omega=\frac{f(V_\mu)}{g_\mu^\omega},
 \qquad
 g_\mu^\omega=t^{-\sum_i(i-1)\mu_i}
 \prod_{i<j}\prod_{d=0}^{\mu_i-\mu_j-1}
 \frac{\theta(t^{j-i}Q^d)}{\theta(t^{j-i+1}Q^d)} .
\]
The subscript on $V_\mu$ indicates the full tuple.
On an allowed edge the identity
\[
 \prod_{j\ne i}h_+(V_i/V_j)\frac{g_{\mu+e_i}^\omega}{g_\mu^\omega}
 =\prod_{j<i}R_\omega(V_i/V_j)
\]
and its downward counterpart follow by cancellation. They give
$\langle\rho_{2,\omega}(a)v,f\rangle_\omega
=\langle v,\rho_{3,\omega}(\sigma_\omega a)f\rangle_\omega$.
In particular, Theorem~\ref{rp:miki:universal} lifts the finite transposition.

\begin{corollary}
Let $V_0=(t^{N-1},\ldots,1)$. The following kernel is symmetric in
$\mu,\nu$.
\begin{equation}\label{rp:miki:kernel}
 \langle P_\mu^\omega,\U_N P_\nu^\omega\rangle_\omega
 =\frac{P_\mu^0(V_0)P_\nu^0(V_\mu)}
 {G(V_0)J_\mu J_\nu}.
\end{equation}
\end{corollary}
\begin{proof}
The pairing $\langle Jv,G^{-1}f\rangle_\omega$ has the trigonometric
adjoint by \eqref{rp:miki:gauges} and \eqref{rp:miki:split}. Its ratio on each weight
to the ordinary evaluation pairing is
$J_\mu g_\mu^0/(g_\mu^\omega G(V_\mu))$. Adjointness across each
allowed edge forces this ratio to be constant on the connected
signature graph. Evaluation at zero gives $1/G(V_0)$. Now use
$1/g_\mu^0=P_\mu^0(V_0)$ and Macdonald evaluation symmetry
\cite[Ch.~VI, \S6]{MacdonaldBook}. Determinant twists extend both formulas.
\end{proof}

\paragraph{The rotated spectral invariants.}
In the commutative level-zero Cartan let
\[
 \Tt(z)=\exp\!\left(-\sum_{m>0}
 \frac{z^m p_m+\omega^m z^{-m}p_{-m}}{m(1-\omega^m)}\right),
 \qquad \Hh(z)=\frac{\Tt(z)}{[z^0]\Tt(z)} .
\]
Here $[z^0]$ extracts the constant Laurent coefficient. At each order
in $\omega$ the negative tail in $z$ is finite. The denominator is a unit.
By Theorem~\ref{rp:edim:th:cartan}, $\rho_{2,\omega}(\Hh(z))=D_0^{-1}D(z)$.
Let $Y_i$ be trigonometric Cherednik operators normalized so symmetric
functions of $Y$ have eigenvalues given by $V_\mu$ on $P_\mu^0$.
Theorem~\ref{rp:miki:inter} gives
\begin{equation}\label{rp:miki:rotateks}
 \rho_{3,\omega}(\Rot_\omega\Hh(z))=
 G^{-1}\frac{\prod_i\theta(zY_i)}
 {[z^0]\prod_i\theta(zY_i)}G .
\end{equation}
Only symmetric functions of $Y_i$ enter. In particular for elementary
symmetric functions $e_r$ expressed in the power sums $p_m$,
$\rho_{3,\omega}(\Rot_\omega e_r)=G^{-1}\D_r(0)G$.

\subsubsection{Recovering the ordinary elliptic Ruijsenaars family}
Let $T_I=\prod_{i\in I}T_i$. The target Hamiltonians are
\[
 \D_r(\omega)=t^{\binom r2}\sum_{|I|=r}
  \prod_{i\in I,\ j\notin I}h_+(X_i/X_j)\,T_I .
\]
On the level-zero algebra introduce the commuting linear operators
\[
 M_m(A)=p_m A,\qquad
 \partial_m(A)=\frac{[A,p_m]}{Q^m-1}\quad(m\ne0).
\]
They commute since the $p_m$ commute. Set
\begin{equation}\label{rp:miki:E}
 \mathcal E=\exp\!\left[-\frac12\sum_{m>0}d_m b_m
 \left\{\partial_m(M_{-m}-\partial_{-m})
 +Q^{-m}\partial_{-m}(M_m-\partial_m)\right\}\right].
\end{equation}
This is a linear operation on elements. It need not preserve products.

To deduce commutativity in the algebra from the particle actions,
we give a rank bound for detecting finite sums of words. We include
both signs of the roots for the application to the spherical current
of Section~\ref{dbr:hall}.
\begin{lemma}\label{rp:miki:sep}
In trigonometric DIM at level $(0,0)$ over $\K=\C(Q,t)$, set
$C^{1/2}=K^{1/2}=1$, omit the
degree operators and assign costs
\[
 c(p_m)=|m|\quad(m\ne0),\qquad c(\ell^\pm_n)=\max(1,|n|).
\]
Let $F_D$ be the span of words of total cost at most $D$, including
the unit. For every integer $D\ge0$ the ordinary particle action
$\rho_N=\rho_{3,0}^{(N)}$ is injective on $F_D$ whenever
$N\ge\max(1,D)$. This bound is sharp for $D\ge2$. The actions in
all ranks jointly separate the algebra and its $\omega$-adic
extension. Moreover $P_m=\Rot_0(p_m)$ belongs to $F_{|m|}$ for
every $m\ne0$.
\end{lemma}
\begin{proof}
Move the Cartan letters to the left and place the $\ell^-$ letters
before the $\ell^+$ letters. Neither operation raises the cost.
Commuting $p_m$ past a root of index $i$ gives a correction of
index $i+m$. The mixed bracket of roots of indices $i,j$ has cost
at most $|i+j|$ by the exponential formulas for $\phi^\pm$ above.
At $i+j=0$ it vanishes at this level. The ordering terminates by
induction first on the number of roots, then on the number of
inversions between signs, then on the number of pairs in which
a root precedes a Cartan letter.

Suppose the ordered sum acts by zero. Among terms of maximal root
length fix the numbers $r,s$ of $\ell^-,\ell^+$ letters, respectively.
Choose disjoint sets $A,B$ of these sizes in $\{1,\ldots,N\}$,
possible since $r+s\le D\le N$. The coefficient of $T_A T_B^{-1}$
vanishes. Indeed at generic $X$ the finitely many shifted tuples
are distinct modulo permutations, so symmetric Laurent polynomials
interpolate their values. The sum of the absolute shift exponents
is $r+s$. Thus only terms with the chosen numbers of roots can
contribute, and each index in $A\cup B$ occurs exactly once.

Set $\omega=0$ in $h_\pm$. The factors involving an index outside
$A\cup B$ are common to all orders within each block, as is the
product over $a\in A$, $b\in B$ of
$h_+(X_a/X_b)h_-(X_b/(QX_a))$. Divide out these nonzero factors.
For two indices in the same block, with $z$ the ratio of their
coordinates in word order, the factors are
\[
 h_+(z)h_+(1/(Qz))=tR_0(z),\qquad
 h_-(z)h_-(Q/z)=t^{-1}R_0(1/z).
\]
Thus a forward word with modes $n_1,\ldots,n_r$ contributes the
sum over permutations of the variables $x=X_A$ of
\begin{equation}\label{rp:miki:shuffle}
 x_1^{n_1}\cdots x_r^{n_r}
 \prod_{a<b\le r}tR_0(x_a/x_b).
\end{equation}
For the backward word use $s$ variables $x=X_B/Q$ and replace
each pair factor by $t^{-1}R_0(x_b/x_a)$.

Both maps, denoted $\operatorname{Sh}^-$ and $\operatorname{Sh}^+$
respectively, are injective on the corresponding root halves.
For the forward block use the parameter triple $(Q^{-1},t,Q/t)$
of~\cite{RepFJMM} and identify $e_n^{\rm FJMM}$ with
$\ell^-_n/(Q-1)$. With this triple the factor
$(1-q_1^r)(1-q_2^r)(1-q_3^r)$ is $r(Q^r-1)c_r$ for $r>0$,
the negative of $\kappa_r$ in our convention. Inverting the parameter triple reverses the order of the two
variables in the quadratic exchange factor and interchanges the
root directions. The shuffle argument uses only one root half at a time. The full change of generators is given
in~\eqref{rep:co-dict}. The kernel in \cite[Prop.~3.1]{RepFJMM} satisfies
\[
 k(z)=\frac{(1-Q^{-1}z)(1-tz)(1-Qz/t)}{(1-z)^3},\qquad
 \frac{tR_0(z)}{k(z)}=\frac{t(1-z)^2}{(1-Qz)(1-Q^{-1}z)} .
\]
The quotient is invariant under $z\mapsto1/z$, so the permutation
sum in~\eqref{rp:miki:shuffle} differs from the shuffle image by
a common nonzero symmetric factor, including the scalar for the
normalization of symmetrization and of the generators. In particular,
a zero sum gives a zero word combination already in the corresponding
root half of \cite{RepFJMM}, hence also after central specialization. The anti-involution $\sigma_0$
reverses all pairs and exchanges the signs, giving the other map
up to a nonzero scalar. The variables of the two blocks are
independent, so the tensor product of the maps is injective over $\K$.

Group the terms with these $r,s$ by their Cartan monomial
$p_\lambda=\prod_{m\in\lambda}p_m$, where $\lambda$ is a multiset
of nonzero integers. Write $C_\lambda$ for the sum of the corresponding
tensors of the two root words, including their scalar coefficients.
The vanishing shift coefficient now gives
\[
 \sum_\lambda p_\lambda(X)
 \bigl(\operatorname{Sh}^-\otimes\operatorname{Sh}^+\bigr)
 (C_\lambda)(X_A,X_B/Q)=0,\qquad
 p_\lambda(X)=\prod_{m\in\lambda}\sum_{i=1}^N X_i^m .
\]
There are at least $D-r-s$ unused variables and
$\sum_{m\in\lambda}|m|\le D-r-s$. Choose a longest remaining
multiset and assign its exponents to distinct unused variables,
with exponent zero on all other unused variables. Only this multiset
can produce the resulting Laurent monomial, since each chosen
variable needs a separate factor. Its coefficient in $p_\lambda(X)$
is the product of the factorials of the multiplicities, even when
opposite signs occur. Comparing these coefficients in $\K(X_A,X_B)$
in descending order of multiset length shows that each shuffle
image vanishes. Hence each $C_\lambda$ is zero, so multiplying the
tensor factors gives zero in the algebra. Repeat for all pairs
$r,s$ of maximal length and descend in root length to prove injectivity.

For $D\ge2$ the elementary function $e_D$ has cost at most $D$ by
Newton's identities. It vanishes in ranks below $D$ and acts by
multiplication by $X_1\cdots X_D$ in rank $D$, proving sharpness.
Joint separation follows by taking a cost bound for each coefficient
separately.

Finally, for $m>0$ and $\epsilon=\pm1$, the mixed bracket
$[\ell^\epsilon_{\epsilon m},\ell^{-\epsilon}_0]$ is a nonzero
multiple of $p_{\epsilon m}$ plus products of $p_{\epsilon j}$
with $0<j<m$ and total index in absolute value $m$. This follows
from the linear term of the Cartan exponential and $c_{\epsilon m}\ne0$.
By the Cartan brackets and~\eqref{rp:miki:cycle}, the rotated
bracket is a nonzero scalar multiple of
\[
 \bigl[(\operatorname{ad}\ell^{-\epsilon}_0)^m p_\epsilon,
        p_{-\epsilon}\bigr].
\]
The first inner bracket produces a root of index $\epsilon$.
After the $m$ inner brackets each word has $m$ roots, one of
index $\epsilon$ and the others of index zero. The outer bracket
subtracts $\epsilon$ from one index at a time, so each letter
still costs one. Induction on $m$ treats the lower products and
gives $P_{\epsilon m}\in F_m$ in the $\ell^{-\epsilon}$ half.
\end{proof}

\begin{theorem}\label{rp:miki:ers}
Define the following elements in the completed level-zero algebra.
\[
 A_r=\mathcal E(\Rot_\omega e_r),\qquad r\ge1 .
\]
The $A_r$ commute pairwise and are independent of $N$. The same holds
for the family $\Rot_\omega^{-1}A_r$. For every $N$
\[
 \rho_{3,\omega}(A_r)=\D_r(\omega),\qquad
 \rho_{2,\omega}(\Rot_\omega^{-1} A_r)=\U_N^{-1}\D_r(\omega)\U_N .
\]
For $r>N$ both images vanish. In particular $A_1=y^-_0$.
\end{theorem}
\begin{proof}
On a term $a_I(X)T_I$ the operation $\partial_m$ inserts
$\sum_{i\in I}X_i^m$, and $M_m-\partial_m$ inserts the complementary
sum. Thus \eqref{rp:miki:E} multiplies this coefficient by
\begin{equation}\label{rp:miki:cut}
 \exp\!\left[-\frac12\sum_{m>0}d_m b_m
 \sum_{i\in I,\ j\notin I}\big((X_i/X_j)^m+Q^{-m}(X_j/X_i)^m\big)\right].
\end{equation}
This is precisely the ratio of the coefficients of $T_I$ in
$\D_r(\omega)$ and $G^{-1}\D_r(0)G$. Indeed the logarithm of
$h_+(s;\omega)/h_+(s;0)$ is
\[
 \sum_{m>0}d_m\big((1-t^m)s^m+(1-t^{-m})s^{-m}\big).
\]
Subtract the logarithm of $G(Q_I X)/G(X)$ from the sum over cross
pairs. The terms with both indices in $I$ or both outside $I$ cancel
in the latter ratio, leaving \eqref{rp:miki:cut}. Theorem~\ref{rp:miki:inter} proves
the second identity.

Since $\F$ fixes the Cartan modes, $\F(A_r)=\mathcal E(\Rot_0 e_r)$.
By~\eqref{rp:miki:gauges} its images under $\rho_{3,0}$ are
$G\D_r(\omega)G^{-1}$, which commute by the Ruijsenaars theorem
\cite{QEllLNS}. Lemma~\ref{rp:miki:sep} applied coefficientwise
gives $[\F(A_r),\F(A_s)]=0$ and likewise $\F(A_1-y^-_0)=0$,
since $\rho_{3,\omega}(y^-_0)=\D_1(\omega)$. The isomorphism
$\F$ gives the assertions in the elliptic algebra.
\end{proof}

For $r=1$ the entire correction is already visible in the factor
$L(w)$ of \eqref{rp:miki:split}. For $r=N$ there are no cross pairs.
For generic coupling and $0<r<N$ the factor depends on the shifted
subset. In particular, if $C_I(X)$ denotes \eqref{rp:miki:cut}, the mirror
operator on the branching waves is explicitly
\[
 \rho_{2,\omega}(\Rot_\omega^{-1}A_r)
 =J\left(t^{\binom r2}\sum_{|I|=r} C_I(X)
 \prod_{i\in I,\ j\notin I}\frac{1-tX_i/X_j}{1-X_i/X_j}T_I\right)J^{-1}.
\]
Here $J$ changes the wave basis as in the proof of Theorem~\ref{rp:miki:inter}.

\subsubsection{An obstruction to a direct exchange of the Hamiltonian algebras}
Could another formal rotation send the same Cartan to the ordinary
eRS Hamiltonians? A necessary condition can be read off on a square
of weights, independently of the explicit dressing.

\begin{theorem}\label{rp:miki:obs}
Fix $N\ge2$. Let $\Phi$ be a continuous $\K[[\omega]]$-algebra
automorphism of the level-zero algebra reducing to $\Rot_0$.
In the ordinary polynomial module the image
$\rho_{3,\omega}(\Phi(p_1))$ cannot belong to
\[
 \K[\D_1(\omega),\ldots,\D_{N-1}(\omega),
           \D_N(\omega)^{\pm1}][[\omega]]
\]
for generic $Q,t$. The same conclusion holds with $p_1$ replaced by
the first normalized KS mode $H_1=-[z^1]\Hh(z)$.
\end{theorem}
\begin{proof}
Write $A,B',Z$ for the images under $\rho_{3,\omega}\Phi$ of
$p_1,p_2,y^+_0$. Their relations include
\begin{equation}\label{rp:miki:nested}
 [A,B']=0,\qquad [B',Z]=\frac{Q+1}{Q-1}[A,[A,Z]] .
\end{equation}
This follows from $[p_m,y^+_n]=(Q^m-1)y^+_{m+n}$.
Modulo $\omega$, $A$ is the first Macdonald operator and $Z$
multiplies by $\sum X_i$. The simple Macdonald spectrum permits
formal diagonalization of $A$ order by order, also diagonalizing
$B'$. At each order only finitely many basis coefficients of each
wave occur. Write $a_\mu,b'_\mu$ for the eigenvalues in this basis.

For every legal step the matrix entry of $Z$ from $\mu$ to
$\mu+e_i$ is a unit by the Macdonald Pieri rule. On these entries
\eqref{rp:miki:nested} yields, with $\Delta_i f_\mu=f_{\mu+e_i}-f_\mu$,
\[
 \Delta_i b'_\mu=\frac{Q+1}{Q-1}(\Delta_i a_\mu)^2 .
\]
Compute $b'_{\mu+e_i+e_j}-b'_\mu$ along the two paths of a legal square.
Subtracting gives
\[
 (\Delta_i a_\mu-\Delta_j a_\mu)\Delta_i\Delta_j a_\mu=0 .
\]
The first factor has constant term $(Q-1)(V_i-V_j)\ne0$. Therefore
\begin{equation}\label{rp:miki:zero}
 \Delta_i\Delta_j a_\mu=0\qquad(i\ne j).
\end{equation}

Suppose $A$ belongs to the stated eRS algebra. The elementary
symmetric functions of $V$ are algebraically independent on the
dominant lattice. Hence $A=\D_1(\omega)+\omega F(\D(0))+O(\omega^2)$
with $F$ polynomial allowing the inverse determinant. In particular
\[
 a_\mu=\sum_i V_i+\omega\big(E^{(1)}(V)+f(V)\big)+O(\omega^2),
\]
where $E^{(1)}$ is the first variation of the ordinary eRS energy
and $f$ is symmetric Laurent. If the hypothesis instead concerns
$H_1$, then
$H_1=p_1+\omega(p_1+e_2p_{-1}-p_1^2p_{-1})+O(\omega^2)$
by expanding the normalized product. Under the trigonometric
rotation this changes only $f$. The same necessary condition
\eqref{rp:miki:zero} applies to $a_\mu$ in both cases.

\paragraph{The first elliptic correction.}
Put $D=\D_1(0)$ and let $M_s$ here denote multiplication by
$\sum_i X_i^s$. Differentiating the theta ratios at zero gives
\[
 \D_1'(0)=
 \sum_{s=\pm1}(1-t^s)
 \left(M_{-s}\frac{[D,M_s]}{Q^s-1}-D\right).
\]
Indeed the bracket inserts $X_i^s$ on the $i$th shift and subtracting
$D$ removes the self term. The diagonal matrix element on a Macdonald
polynomial is its eigenvalue correction. The upward and downward
Pieri paths give
\begin{align}
 E^{(1)}(V)=\sum_i V_i\bigg[
 &(1-t)\left(\prod_{k\ne i}R_0(V_i/V_k)-1\right)\notag\\
 {}+{}&(1-t^{-1})\left(\prod_{k\ne i}R_0(V_k/V_i)-1\right)
 \bigg].\label{rp:miki:first}
\end{align}
On an upward step the returning coefficient contributes precisely
the complementary factors with $k>i$. The downward step gives the
reverse product. These formulas include the walls by vanishing.

Along a generic point of $V_j=QV_i$ the upward $i$ and downward $j$
terms share the singular factor $R_0(V_i/V_j)$. The sum of their
multipliers on the divisor is
\[
 (1-t)(1-Q/t)V_i\prod_{k\ne i,j}R_0(V_i/V_k)\ne0 ,
\]
using $R_0(s)=R_0(1/(Qs))$. Consequently
$\Delta_i\Delta_j E^{(1)}$ has a pole at $V_j=Q^2V_i$ contributed
only by the term where $V_i$ alone is shifted. No Laurent correction
can cancel it. The legal squares with sufficiently large gaps are
Zariski dense by independent variation of the gaps and the last
weight. Thus \eqref{rp:miki:zero} fails at order one. This proves
Theorem~\ref{rp:miki:obs}.
\end{proof}

\paragraph{A two-particle witness.}
For $\mu=(k,0)$ put $y=Q^k$. Formula \eqref{rp:miki:first} simplifies to
\[
 E^{(1)}(t y,1)=
 \frac{(1+ty)y(t-Q)^2(t-1)^2}
 {t(ty-Q)(Qty-1)} .
\]
At $Q=1/2$, $t=1/3$ and $\mu=(1,0)$, one obtains
\[
 E^{(1)}_{(2,1)}-E^{(1)}_{(2,0)}-E^{(1)}_{(1,1)}
 +E^{(1)}_{(1,0)}=-\frac{49}{506}.
\]
This example rules out the exact energy assignment to $p_1$.
The pole argument is needed for the full Laurent algebra statement.
For one particle the cross-pair product is empty. At $t=Q$ the
coefficient $b_m$ vanishes, so the correction in \eqref{rp:miki:cut}
disappears in the particle formulas. The generic rescaling by $c_m$
must be taken before this specialization.

\subsubsection{The two images of the Hamiltonians}
The geometrically defined KS current is diagonal on the branching
waves. The elliptic Miki rotation sends this action to a normalized
theta product in the trigonometric Cherednik spectrum, conjugated by
the square root of a weight ratio. In the reverse direction the
ordinary particle Hamiltonians correspond to the mixed elements
$\Rot_\omega^{-1}A_r$. Equations \eqref{rp:miki:rotateks} and \eqref{rp:miki:E}
give both directions of the comparison. In particular,
\[
 \begin{array}{ccc}
 \text{dual eRS waves}&&\text{ordinary particle variables}\\[3pt]
 P_\mu^\omega&\xrightarrow{\quad\U_N\quad}&
 P_\mu^0(X)/(J_\mu G(X))\\[4pt]
 D_0^{-1}D(z)&\longleftrightarrow&
 G^{-1}\dfrac{\prod_i\theta(zY_i)}
 {[z^0]\prod_i\theta(zY_i)}G\\[10pt]
 \rho_{2,\omega}(\Rot_\omega^{-1}A_r)
 &\longleftrightarrow&\D_r(\omega).
 \end{array}
\]
The kernel \eqref{rp:miki:kernel} is symmetric under exchange of the two
labels. It supplies a formal representation-theoretic mirror.
Theorem~\ref{rp:miki:obs} rules out a direct exchange of the
Hamiltonian algebras by a formal lift of $\Rot_0$ in the specified
completion. The symmetry of the kernel alone gives no common
stationary eigenfunction for the two interacting families.
\par\endgroup

%% file: sections/rep-correction.tex
\subsection{The geometric origin of the Ruijsenaars correction}\label{rep:correction}
\begingroup
\newcommand{\Ad}{\operatorname{Ad}}
\newcommand{\C}{\mathbb C}
\newcommand{\Z}{\mathbb Z}
\newcommand{\K}{\mathbb K}
\newcommand{\D}{\mathsf D}
\newcommand{\Rot}{\mathcal S}
\newcommand{\F}{\mathcal F}
\newcommand{\EE}{\mathcal E}
\newcommand{\JJ}{\mathscr J}
\newcommand{\Gr}{\operatorname{Gr}}
\newcommand{\Stab}{\operatorname{Stab}}
\newcommand{\op}{\mathrm{op}}
\newcommand{\wt}{\operatorname{wt}}
\newcommand{\vv}{\vartheta}

The correction $\EE$ of \eqref{rp:miki:E} takes the rotated elementary
Cartan operators to the ordinary elliptic Ruijsenaars Hamiltonians.
We derive it from complementary stable-envelope restrictions and from
the change of a coproduct twist under a spectral shift. Both derivations
explain the square root in the symmetric normalization. We work over
$\K=\C(Q,t)$ at generic parameters, formally in the elliptic parameter
$\omega$. Every square root of a series $1+O(\omega)$ is chosen to have constant
term one by convention.

\subsubsection{Two particles and the two ends of a shift}
Let $s=X_1/X_2$, and let $T_i$ replace $X_i$ by $QX_i$. Put
\[
 \theta_\omega(s)=(s;\omega)_\infty(\omega/s;\omega)_\infty,\quad
 \vv_\omega(s)=s^{-1/2}\theta_\omega(s),\quad
 h_\omega(s)=\frac{\theta_\omega(ts)}{\theta_\omega(s)}.
\]
Thus $\vv_\omega(1/s)=-\vv_\omega(s)$. The familiar operator is
$\D_1(\omega)=h_\omega(s)T_1+h_\omega(1/s)T_2$.
Write $H(s)=h_\omega(s)/h_0(s)$ for its relative forward coefficient.
After $T_1$ the ratio is $Qs$. The complementary shift $T_2$
returns it to $s$ and scales both positions by $Q$. Its relative
coefficient at the intermediate point is $H(1/(Qs))$.

\paragraph{The stable-envelope calculation.}
In the gauge of Aganagic and Okounkov \cite[eq.~(85)]{IntroAO},
the lower right entry of the nontrivial $2\times2$ block for
$T^*\mathbb P^1$ is
\[
 D_\omega(u)=\frac{\vv_\omega(u)}{\vv_\omega(u/\hbar)},\qquad \hbar^{-1}=t .
\]
This entry is independent of the K\"ahler variable. Its reciprocal
is $t^{-1/2}h_\omega(u)$. Use this entry in the outward and
complementary channels, with the order of the two lines reversed
on the return. Direct inversion of theta arguments gives
\begin{equation}\label{rp:correction:basic}
 \frac{1}{D_\omega(s)D_\omega(1/(Qs))}
 =\frac{\theta_\omega(ts)\theta_\omega(Qs/t)}
 {\theta_\omega(s)\theta_\omega(Qs)}=R_\omega(s).
\end{equation}
Therefore the normalized, reversal-invariant half of this product is
\begin{equation}\label{rp:correction:half}
 C(s)=\sqrt{H(s)H(1/(Qs))}
     =\sqrt{\frac{R_\omega(s)}{R_0(s)}}.
\end{equation}
Equation \eqref{rp:correction:basic} uses reciprocals of individual entries.
An entry of the inverse matrix would give a different calculation.

\paragraph{The first check.}
For $b_m=t^m+(Q/t)^m-1-Q^m$ and $d_m=\omega^m/(m(1-\omega^m))$,
the product expansion gives
\begin{equation}\label{rp:correction:logc}
 \log C(s)=-\frac12\sum_{m>0}d_m b_m(s^m+Q^{-m}s^{-m}).
\end{equation}
Thus $C(s)=1-\frac{\omega}{2}(t-1)(1-Q/t)(s+1/(Qs))+O(\omega^2)$.
The second shift uses $C(1/s)$. The common shift has correction one.

\subsubsection{Opposite chambers in arbitrary rank}
For $I\subset\{1,\ldots,N\}$ of size $r$, let $Q_I X$ be the
tuple with the entries in $I$ multiplied by $Q$ and put
$T_I=\prod_{i\in I}T_i$. Write $s_{ij}=X_i/X_j$.
Write $\D_r(\omega)=t^{\binom r2}\sum_{|I|=r}a_I^\omega(X)T_I$, where
\[
 a_I^\omega(X)=\prod_{i\in I,j\notin I}h_\omega(s_{ij}),\qquad
 H_I(X)=a_I^\omega(X)/a_I^0(X).
\]
\begin{proposition}\label{rp:correction:stab}
Take the base polarization of $T^*\Gr(r,N)$ and fiber weight
$t=\hbar^{-1}$. At the coordinate plane $I$, choose a chamber
$\mathfrak C_I$ in which the base directions are attracting.
In the odd theta trivialization put
\[
 f_I^\omega(X)=
 \frac{\Stab_{\mathfrak C_I}(I)|_I}
      {\Stab_{-\mathfrak C_I}(I)|_I}.
\]
Then $f_I^\omega=t^{-r(N-r)/2}a_I^\omega$. With the complementary
plane in $T^*\Gr(N-r,N)$ at the shifted tuple, one has
\begin{equation}\label{rp:correction:circle}
 C_I(X)^2=
 \frac{f_I^\omega(X)f_{I^c}^\omega(Q_I X)}
 {f_I^0(X)f_{I^c}^0(Q_I X)}
 =\prod_{i\in I,j\notin I}\frac{R_\omega(s_{ij})}{R_0(s_{ij})} .
\end{equation}
Here a superscript zero on a diagonal factor denotes the trigonometric
limit in the same trivialization.
\end{proposition}
\begin{proof}
The base and fiber directions have respective weights
$s_{ij}^{-1},ts_{ij}$. By the normalization on the diagonal
\cite[eqs.~(45), (49), (75)]{IntroAO}, the numerator contributes
$(-1)^{r(N-r)}\prod\vv_\omega(ts_{ij})$ and the denominator
$\prod\vv_\omega(s_{ij}^{-1})$. The signs cancel.
The second ratio uses $1/(Qs_{ij})$. Apply \eqref{rp:correction:basic} to each pair.
One may equivalently fix the initial plane $\{1,\ldots,r\}$ and
one block chamber and take their Weyl translates.
\end{proof}
\paragraph{Why a square root is forced.}
The complement taken at the target defines a reversal on relative
coordinates, since $Q_{I^c}Q_I X=QX$. In the symmetric normalization
the coefficient $C_I$ should agree in both directions, while the
ratio of scalar gauges should invert. Thus if
$H_I=C_I G(Q_I X)/G(X)$ with $G(QX)=G(X)$, the two equations force
\eqref{rp:correction:circle}. One formal gauge works for every subset. Set
\[
 W(s)=\frac{\Gamma(ts;\omega,Q)\Gamma(s;0,Q)}
 {\Gamma(s;\omega,Q)\Gamma(ts;0,Q)},\qquad
 G(X)^2=\prod_{i\ne j}W(s_{ij}) .
\]
Here $\Gamma(Qu;\omega,Q)=\theta_\omega(u)\Gamma(u;\omega,Q)$.
Hence $W(Qs)/W(s)=H(s)$ and
$G(Q_I X)^2/G(X)^2=H_I(X)/H_{I^c}(Q_I X)$. These identities can
also be read coefficientwise in $\omega$. The square of $G$ is the
relative Ruijsenaars weight \cite[eq.~(5.63)]{QEllLNS}. It follows that
multiplying each coefficient of $G^{-1}\D_r(0)G$ by $C_I$ gives
$\D_r(\omega)$, including its common factor $t^{\binom r2}$.

\subsubsection{A single elliptic genus and the operator on correspondences}
There is another realization of the product in \eqref{rp:correction:circle}.
Here the cotangent fiber has weight $Q$ and the genus insertion
has weight $t^{-1}$. The stable-envelope calculation instead used
fiber weight $t$ and a shift by $Q$. Keeping the two assignments
separate is essential.

\begin{theorem}\label{rp:correction:genus}
Let $Y=T^*\Gr(r,N)$ and define the contribution at the fixed point $I$
to the equivariant elliptic genus in the odd theta convention by
\[
 Z_I^\omega=\prod_{w\in\wt(T_IY)}
                 \frac{\vv_\omega(w/t)}{\vv_\omega(w)} .
\]
Then $Z_I^\omega=\prod_{i\in I,j\notin I}R_\omega(s_{ij})$ and
$C_I^2=Z_I^\omega/Z_I^0$. The square root of the relative class on the
Grassmannian acts on the shifted correspondence by $\EE$.
\end{theorem}
\begin{proof}
At $I$ the tangent weights of $Y$ occur in pairs $s^{-1},Qs$.
Their contribution is
\[
 \frac{\vv_\omega(1/(ts))\vv_\omega(Qs/t)}
      {\vv_\omega(1/s)\vv_\omega(Qs)}=R_\omega(s).
\]
In particular for $N=2$ the two contributions are $R_\omega(s)$
and $R_\omega(1/s)$. The normalization is performed before summing
over fixed points. For a gauge-theoretic derivation see
\cite[eq.~(4.62)]{RepBEHT}, with $X_i=e^{2\pi i\xi_i}$,
$t=e^{-2\pi iz}$, $Q=e^{2\pi i(\lambda-z)}$, $\omega=e^{2\pi i\tau}$.

Let $S$ be the tautological subbundle of a trivial equivariant bundle
$V$ with weights $X_i$ and put $U=S\otimes(V/S)^\vee$.
In completed equivariant $K$-theory with rational coefficients the
square root is the globally defined multiplicative class
\begin{equation}\label{rp:correction:class}
 \exp\!\left[-\frac12\sum_{m>0} d_m b_m
 \big(\Psi^m U+Q^{-m}\Psi^m U^\vee\big)\right],
\end{equation}
where $\Psi^m$ denotes the Adams operation. Indeed the relative
theta factors have their zero-order Euler factors canceled, and
\eqref{rp:correction:logc} computes the logarithm on each character.

On the shift correspondence $V'=V+(Q-1)S$ at the fixed point.
The two operations on an operator $A$ are
\[
 M_m(A)=p_m A,\qquad \partial_m(A)=\frac{[A,p_m]}{Q^m-1},
 \qquad p_m(X)=\sum_i X_i^m \quad(m\ne0).
\]
On $a_I(X)T_I$, the second inserts
$(p_m(Q_I X)-p_m(X))/(Q^m-1)=\sum_{i\in I}X_i^m$ and
$M_m-\partial_m$ inserts $\sum_{j\notin I}X_j^m$.
Consequently \eqref{rp:correction:class} gives exactly
\begin{equation}\label{rp:correction:E}
 \EE=\exp\!\left[-\frac12\sum_{m>0}d_m b_m
 \{\partial_m(M_{-m}-\partial_{-m})+
 Q^{-m}\partial_{-m}(M_m-\partial_m)\}\right].
\end{equation}
All operators in this exponent commute. This proves the assertion.
\end{proof}

\subsubsection{The spectral difference of a Cartan twist}
We now give an independent algebraic derivation. In the normalized
level-$(0,0)$ toroidal algebra use the primitive commuting power sums
$p_m$, $m\ne0$, with coproduct $\Delta_0$. Throughout we use the
tensor order of \cite[eqs.~(2.66)--(2.68)]{RepKO}.
\begin{theorem}\label{rp:correction:twist}
Let
\begin{equation}\label{rp:correction:J}
 \JJ=\exp\!\left[\sum_{m>0}\frac{d_m b_m}{2(1-Q^m)}
 (p_{-m}\otimes p_m-p_m\otimes p_{-m})\right].
\end{equation}
This is a counital two-cocycle satisfying $\JJ_{21}=\JJ^{-1}$.
Let $\tau_Q(p_m)=Q^m p_m$ and let $\Pi$ be the action of the two
Cartan copies on operators specified by
\[
 \Pi(p_m\otimes1)=\partial_m,\qquad
 \Pi(1\otimes p_m)=M_m-\partial_m .
\]
Then the correction is exactly
\begin{equation}\label{rp:correction:diff}
 \EE=\Pi\!\left(\JJ\big((\tau_Q\otimes1)\JJ\big)^{-1}\right).
\end{equation}
\end{theorem}
\begin{proof}
Primitivity and commutativity make both sides of the cocycle equation
equal to $\JJ_{12}\JJ_{13}\JJ_{23}$. The counit kills the logarithm.
In the spectral quotient the two coefficients of
$p_{-m}\otimes p_m$ and $p_m\otimes p_{-m}$ acquire respectively
$1-Q^{-m}$ and $1-Q^m$. Since $(1-Q^{-m})/(1-Q^m)=-Q^{-m}$,
applying $\Pi$ gives \eqref{rp:correction:E}.
\end{proof}

\paragraph{Two particles.}
On the characters $X_1,X_2$ the twist specializes to
\[
 j(s)=\exp\!\left[\sum_{m>0}\frac{d_m b_m}{2(1-Q^m)}
 (s^{-m}-s^m)\right],\qquad
 \frac{j(s)}{j(Qs)}=C(s).
\]
In particular, $j(s)T_1j(s)^{-1}=C(s)T_1$. For $T_2$ exchange
the order of the two characters. Its conjugating factor is
$j(1/s)=j(s)^{-1}$. A single scalar conjugation on the whole
difference algebra cannot produce $\EE$. In fact
\[
 \EE(T_1)\EE(T_2)=C(s)^2 T_1T_2,\qquad \EE(T_1T_2)=T_1T_2 .
\]

\paragraph{Arbitrary rank.}
Place the shifted block $I$ first and its complement second.
Evaluating \eqref{rp:correction:J} yields $j_I(X)=\prod_{i\in I,j\notin I}j(s_{ij})$.
Consequently $\EE(a_I T_I)=j_I(a_I T_I)j_I^{-1}$ with coefficient
ratio $j_I(X)/j_I(Q_I X)=C_I(X)$. The ordering depends on $I$.
The operator formula \eqref{rp:correction:diff} implements the appropriate split
on every summand at once.

\subsubsection{Comparison with the eDIM coproduct}
We verify that \eqref{rp:correction:J} is the twist of the actual currents in the
symmetric normalization of Section~\ref{rep:mirror}. All tensor formulas on currents
use the Drinfeld completion, or admissible tensor products on which
the modes act. The Cartan twist itself needs only the $\omega$-adic
completion.

Write $y^\pm=x^\pm/a^\pm_\omega$ for the normalized elliptic root
currents, $\ell^\pm$ for their trigonometric counterparts, and
$\psi^\pm_\omega$ for the two Cartan currents. Here
\[
 a^\pm_\omega=(1-t^{\pm1})
 \frac{(\omega(t/Q)^{\pm1};\omega)_\infty(\omega t^{\mp1};\omega)_\infty}
 {(\omega;\omega)_\infty(\omega Q^{\mp1};\omega)_\infty},\qquad
 c_m=\frac{(1-t^{-m})(1-(t/Q)^m)}{m},\qquad p_m=\alpha_m/c_m.
\]
Put
\[
 k(w)=\exp\!\left[-\frac12\sum_{m>0}d_m b_m
 (w^mp_{-m}+Q^{-m}w^{-m}p_m)\right],\quad
 L(w)=k(w)\exp\!\left[\frac12\sum_{m>0}d_m b_m(1+Q^{-m})\right].
\]
The symmetric dressing $\F$ of \eqref{rp:miki:B}--\eqref{rp:miki:split} fixes $p_m$
and satisfies
\[
 \F(y^+)=L\ell^+,\quad \F(y^-)=\ell^-L,\quad
 \F(\psi^\pm_\omega)=\psi^\pm_0 k^2 .
\]
The last formula follows by expanding the two Cartan logarithms in
\cite[Def.~2.3]{RepKO} and using $mc_{-m}=b_m=-mQ^mc_m$.

\begin{proposition}\label{rp:correction:coprod}
In the opposite Drinfeld convention the transported coproduct is
\begin{equation}\label{rp:correction:transport}
 (\F\otimes\F)\Delta^{\op}_\omega\F^{-1}
      =\Ad_{\JJ}\circ\Delta_0 ,
 \qquad \Delta_0:=\Delta_{\mathrm{KO},0}^{\op} .
\end{equation}
\end{proposition}
\begin{proof}
The elliptic coproduct on $y^+$ is $y^+\otimes1+\psi^-_\omega\otimes y^+$,
and on $y^-$ it is $1\otimes y^-+y^-\otimes\psi^+_\omega$.
The Cartan is primitive in logarithmic modes. Thus $k$ is group-like,
while the scalar in $L$ occurs only once under the coproduct.
Undoing $L$ gives the two transported formulas at $w$,
\begin{align*}
 \widetilde\Delta(\ell^+)&=\ell^+\otimes k^{-1}+\psi^-_0 k\otimes\ell^+,\\
 \widetilde\Delta(\ell^-)&=k^{-1}\otimes\ell^-+\ell^-\otimes\psi^+_0 k .
\end{align*}
For example $[p_m,\ell^-(w)]=(1-Q^m)w^m\ell^-(w)$ implies
\[
 [\log\JJ,1\otimes\ell^-]=-\log k\otimes\ell^-,
 \qquad [\log\JJ,\ell^-\otimes1]=\ell^-\otimes\log k .
\]
The positive root reverses the signs. Exponentiating proves both
formulas. The Cartan terms commute with $\JJ$.
\end{proof}
In particular the factors in \eqref{rp:correction:diff} come from the same dressing
that intertwines the two particle modules. No new dynamical parameter
has been fitted to the Hamiltonian.

\subsubsection{The shifted cocycle before setting the central charge to one}
Let $C$ now denote the first central element of DIM, with
$\Delta_0 C=C\otimes C$, and $C_i$ its value on factor $i$.
The scalar $C(s)$ of \eqref{rp:correction:half} always has an argument.
Use the Cheewaphutthisakun-Kanno conventions
\cite[eqs.~(2.2)--(2.9)]{RepCK} with
$(q_1,q_2,q_3)=(Q,t^{-1},t/Q)$,
$\kappa_m^{\rm CK}=\prod_{i=1}^3(q_i^m-1)$.
Denote their Cartan modes of (2.5) by $\beta_{\pm m}$ to distinguish
them from our scalar $b_m$. Their twistor is
\begin{equation}\label{rp:correction:ck}
 F_{\rm CK}(\omega)=
 \exp\!\left[\sum_{m>0}
 \frac{m\omega^m C_2^{-m}}
 {\kappa_m^{\rm CK}(1-\omega^m C_2^{-2m})}
 \,\beta_m\otimes\beta_{-m}\right].
\end{equation}
It satisfies the shifted cocycle identity below. With $C=1$,
$\beta_{\pm m}=c_{\pm m}p_{\pm m}$, hence
\[
 F_{\rm CK}=\exp\!\left[-\sum_{m>0}
 \frac{d_mb_m}{1-Q^m}\,p_m\otimes p_{-m}\right].
\]
\begin{proposition}\label{rp:correction:shifted}
Let $B(\omega)$ be a counital, invertible Cartan gauge reducing at
$C=1$ to
\[
 B(\omega)=\exp\!\left[\sum_{m>0}
 \frac{d_m b_m}{2(1-Q^m)}p_m p_{-m}\right].
\]
One lift uses the symmetrized product of
$\beta_{\pm m}/c_{\pm m}$ in the exponent. Define
\begin{equation}\label{rp:correction:shiftJ}
 \JJ_C(\omega)=B_1(\omega C_2^{-2})^{-1}B_2(\omega)^{-1}
 F_{\rm CK}(\omega)\,\Delta_0 B(\omega).
\end{equation}
Then $\JJ_C$ satisfies
\begin{equation}\label{rp:correction:coc}
 \JJ_{C,23}(\omega)(1\otimes\Delta_0)\JJ_C(\omega)=
 \JJ_{C,12}(\omega C_3^{-2})(\Delta_0\otimes1)\JJ_C(\omega).
\end{equation}
Its specialization at $C=1$ is precisely \eqref{rp:correction:J}.
\end{proposition}
\begin{proof}
Substitute \eqref{rp:correction:shiftJ}. The neighboring coproducts of $B$ cancel,
leaving the corresponding sides of \cite[eq.~(2.9)]{RepCK} multiplied
on the left by
\[
 B_1(\omega C_2^{-2}C_3^{-2})^{-1}
 B_2(\omega C_3^{-2})^{-1}B_3(\omega)^{-1}
\]
and on the right by $\Delta_0^{(2)} B(\omega)$. This uses only centrality
of the shifts and coassociativity of $\Delta_0$. At $C=1$ all exponents
commute. Primitivity gives
\[
 (B^{-1}\otimes B^{-1}) F_{\rm CK}\Delta_0 B
   =(F_{\rm CK} F_{{\rm CK},21}^{-1})^{1/2}=\JJ .
\]
\end{proof}
\paragraph{Tensor order.}
In \cite[eqs.~(2.19)--(2.22)]{RepCK} the first tensor factor uses
$\omega C_2^{-2}$ and the second uses $\omega$. This agrees with
flipping the balanced tensor product of \cite[eqs.~(2.56)--(2.61)]{RepKO}.
Up to constant root normalizations the currents in these two sets of
coproduct formulas match by
\[
 (E,F)_{\rm CK}(z)=(x^+,x^-)_{\rm KO}(C^{1/2}z),\qquad
 K^\pm_{\rm CK}(z)=\psi^\pm_{\rm KO}(C^{-1/2}z).
\]
For instance the positive root gives
$E(z)\otimes1+K^-(C_1z)\otimes E(C_1z)$, with the two parameters
as above. The central shift becomes trivial for the particle modules,
whereas $\tau_Q$ survives. Formula \eqref{rp:correction:diff} uses commuting Cartan
modes. Equation \eqref{rp:correction:coc} alone does not extend $\Pi$ to nonzero
first central charge.

\subsubsection{Composition produces the full Hall factor}
Set $r_\omega(s)=R_\omega(s)/R_0(s)=C(s)^2$, canceling all zero-order
factors before evaluation. Thus $r_\omega$ is regular as a formal
Laurent series even at a zero or pole of $R_0$. The trigonometric and
elliptic surface kernels in \cite[eqs.~(4.1), (5.62)]{RepN} with
weights $t,Q/t$ are $R_0,R_\omega$, respectively, in multiplicative
coordinates.
One can see the surface behind these factors already at the diagonal
of $\C^2\times\C^2$. If its conormal weights are $t,Q/t$, the derived
restriction of $-\mathcal O_\Delta$ to the diagonal is
$-(1-t)(1-Q/t)=t+Q/t-1-Q$ by the Koszul resolution.
The multiplicative Euler factors of that virtual character tensored
by $s$ are $R_\omega(s)$ and $R_0(s)$ in the two theories.
The logarithm of the relative factor uses precisely $b_m$.

\begin{theorem}\label{rp:correction:prod}
On the level-zero algebra let $\mu$ denote multiplication.
The following associative product satisfies
$\EE(a)\EE(b)=\EE(a\star b)$.
\begin{equation}\label{rp:correction:star}
 a\star b=\mu\exp\!\left[-\sum_{m>0}d_m b_m
 \left(\partial_m\otimes\partial_{-m}+
 Q^{-m}\partial_{-m}\otimes\partial_m\right)\right](a\otimes b).
\end{equation}
In particular if $a=\ell^-(z)$ and $b=\ell^-(w)$, the inserted
factor is $r_\omega(z/w)$.
\end{theorem}
\begin{proof}
Each $\partial_m$ is a derivation. Under multiplication one may
replace $1\otimes M_m$ by
$(M_m+(Q^m-1)\partial_m)\otimes1$ because
$a p_m b=(p_m a+[a,p_m])b$. All these operations commute. For
$P=\log\EE$, compute $P\otimes1+1\otimes P$ minus the operation
obtained by applying $P$ after multiplication. The term
$\partial_m(M_{-m}-\partial_{-m})$ contributes
\[
 \partial_m\otimes\partial_{-m}
       +Q^{-m}\partial_{-m}\otimes\partial_m .
\]
Its companion in \eqref{rp:correction:E} gives the same contribution. Exponentiation
gives \eqref{rp:correction:star}. Since $\EE$ is invertible, the product is associative.
Finally $\partial_m\ell^-(z)=z^m\ell^-(z)$ gives the kernel by
\eqref{rp:correction:logc}. In fact $\EE(\ell^-(z))=\ell^-(z)L(z)$ by moving the
Cartan multipliers to the right. This is the dressed negative root.
\end{proof}

\paragraph{Two related twists.}
To distinguish an operation on products from one on coproducts, set
$u_m=p_m/(1-Q^m)$, so $\partial_m=\operatorname{ad}u_m$.
In the adjoint action the exponential of \eqref{rp:correction:star} is represented
by the tensor
\[
 \mathscr T=\exp\!\left[-\sum_{m>0}d_m b_m
 (u_m\otimes u_{-m}+Q^{-m}u_{-m}\otimes u_m)\right].
\]
This is a Cartan gauge of \eqref{rp:correction:J}. Indeed for
$D=\exp(\tfrac12\sum_{m>0} d_m b_m(1+Q^{-m})u_m u_{-m})$,
\[
 \mathscr T=(D\otimes D)\JJ\Delta_0(D^{-1}).
\]
Compare the logarithms using primitivity and
$(1-Q^{-m})b_m=mc_m(1-Q^m)$. Our convention for \eqref{rp:correction:star}
uses $\mu$ after the action of $\mathscr T$ itself. In \eqref{rp:correction:transport}
the coproduct is conjugated by $\JJ$.

\subsubsection{Flags and integral shifts}\label{rep:flags}
\paragraph{Forgetting an intermediate subspace.}
For disjoint subsets $I,J$, write $a=|I|$, $b=|J|$.
Theorem~\ref{rp:correction:prod} reads
\begin{equation}\label{rp:correction:compose}
 \frac{C_I(X)C_J(Q_I X)}{C_{I\cup J}(X)}
     =\prod_{i\in I,j\in J}r_\omega(X_i/X_j).
\end{equation}
Each pair between $I$ and $J$ contributes $C(s)C(1/(Qs))=C(s)^2$.
Other pairs cancel. The right side is the relative genus contribution
for the cotangent bundle of the fiber of
\[
 \operatorname{Fl}(a,a+b;N)\longrightarrow\Gr(a+b,N).
\]
Indeed the fiber is $\Gr(a,a+b)$ and at the coordinate flag its
cotangent weights are precisely $X_i/X_j$, $i\in I,j\in J$.
Give the cotangent fibers weight $Q$ and apply Theorem~\ref{rp:correction:genus}.
When $a=b=1$ this recovers the $T^*\mathbb P^1$ computation.
For three disjoint subsets, each cross pair occurs once in either
parenthesization. This is the cocycle identity in flag coordinates.

\paragraph{Arbitrary integral shifts.}
For $n\in\Z^N$, the moved character is the virtual bundle
\[
 S_n(X)=\sum_i X_i\frac{Q^{n_i}-1}{Q-1}.
\]
Concretely, let $z$ have weight $Q^{-1}$, and
$\mathcal L_n=\bigoplus_i X_i z^{-n_i}\C[[z]]$.
Then $S_n=Q^{-1}([\mathcal L_n/H]-[\mathcal L_0/H])$ for
$H=\mathcal L_n\cap\mathcal L_0$.
For a single subset shift this is an actual subspace of
$Q^{-1}(z^{-1}\mathcal L_0/\mathcal L_0)$, with the quotient understood
before the character twist. Its weights are $X_i$ for $i\in I$.
Generally $\partial_m$ inserts $\Psi^m S_n$ on $T^n$.
Use $U=S_n(V-S_n)^\vee$ in \eqref{rp:correction:class} to obtain the coefficient
$C_n(X)$ of $\EE(T^n)$. For a second shift $l$, put
$A=S_n(X)$ and $B'=S_l(Q^nX)$. Then $S_{n+l}=A+B'$ and
\[
 \frac{C_n(X) C_l(Q^n X)}{C_{n+l}(X)}
    =r_\omega\big(A(B')^\vee\big)
\]
by \eqref{rp:correction:star}, extending the ratio multiplicatively to virtual
characters. This covers repeated and reverse steps without assigning
an ordinary Grassmannian tangent space to a virtual difference.

\subsubsection{The bundle calculation on a convolution variety}
The composition factor is a class on a tower of ordinary Grassmann
bundles. Consider modifications
\[
 \mathcal L_0\subset \mathcal L_1\subset\cdots\subset \mathcal L_k,
 \qquad \mathcal L_a\subset z^{-1}\mathcal L_{a-1},
 \qquad \dim(\mathcal L_a/\mathcal L_{a-1})=r_a.
\]
Here subscripts index steps of the tower. Denote the resulting
variety by $Y_{\rm conv}$, and pull all bundles to the top. Write
\[
 W_a=\mathcal L_a/z\mathcal L_a,\qquad
 S_a=Q^{-1}(\mathcal L_a/\mathcal L_{a-1}),\qquad S=\sum_a S_a .
\]
Multiplying the lattice quotient by $z$ realizes $S_a$ as a subbundle
of $W_{a-1}$. Consequently the $a$th stage is $\Gr(r_a,W_{a-1})$.
The two finite quotients that enter $W_a-W_{a-1}$ have characters
$Q S_a$ and $S_a$, respectively, so $W_a=W_{a-1}+(Q-1)S_a$.

\begin{proposition}
In equivariant $K$-theory one has
\begin{equation}\label{rp:correction:tower}
 [T^*Y_{\rm conv}]-S(W_0-S)^\vee
 =\sum_{a<b}\left(S_a S_b^\vee+Q^{-1} S_b S_a^\vee\right).
\end{equation}
Applying the multiplicative class of \eqref{rp:correction:class} to this difference
gives $\prod_{a<b} r_\omega(S_a S_b^\vee)$.
\end{proposition}
\begin{proof}
The relative cotangent exact sequences give
$[T^*Y_{\rm conv}]=\sum_b S_b(W_{b-1}-S_b)^\vee$.
Insert $W_{b-1}=W_0+(Q-1)\sum_{a<b}S_a$. Subtracting the virtual
one-step class gives \eqref{rp:correction:tower}. On a pair of weights $s$ and
$Q^{-1}s^{-1}$ the two square roots agree by \eqref{rp:correction:half}, so the
result is $r_\omega(s)$.
\end{proof}
This explains the Hall product on an actual variety even when
successive moves overlap. The one-step comparison on the left of
\eqref{rp:correction:tower} may be virtual. When the total move is minuscule this comparison
reduces to the ordinary flag calculation in Section~\ref{rep:flags}.

\paragraph{The oval 2 normalization.}
The gauge $G$ and the twist in \eqref{rp:correction:J} come from the same function.
Indeed the product expansion of the elliptic gamma function gives
\[
 j(s)^2=\frac{W(1/s)}{W(s)},\qquad
 G(X)^2=\prod_{i<j}W(s_{ij})W(1/s_{ij}).
\]
For $V_i=t^{N-i}Q^{\mu_i}$ the other gauge of \eqref{rp:miki:J}
is the iterated twist divided by its value at the zero weight,
\[
 J_\mu=\prod_{i<j}\frac{j(V_i/V_j)}{j(t^{j-i})}
 =\prod_{i<j}\prod_{k=1}^{\mu_i-\mu_j}
        r_\omega(t^{i-j}Q^{-k})^{-1/2}.
\]
This follows by telescoping $j(s)/j(Qs)$ and using $C(s)=C(1/(Qs))$.

\subsubsection{Consequences for the mirror comparison}
Write $e_r$ for the elementary symmetric functions in the Cartan
power sums and $\Rot_\omega$ for the symmetric Miki rotation of
Section~\ref{rep:mirror}. Its ordinary particle image is
$\rho_{3,\omega}(\Rot_\omega e_r)=G^{-1}\D_r(0)G$. The results give
\[
 \rho_{3,\omega}\!\left(\EE(\Rot_\omega e_r)\right)
   =t^{\binom r2}\sum_{|I|=r}a_I^\omega(X)T_I=\D_r(\omega).
\]
The geometric input is the outward step and the complementary
step at the new point. Their relative product is the normalized
local elliptic genus, and the ratio is accounted for by the change
in the Ruijsenaars weight. The antisymmetric Cartan twist realizes
the remaining square root by a spectral difference.

\paragraph{Scope.}
Three distinctions matter for this identification.
\begin{itemize}
 \item The stable-envelope computation uses specific diagonal
 restrictions in opposite chambers. The two-particle formula singles
 out a K\"ahler-independent entry in the Aganagic-Okounkov gauge.
 The off-diagonal entries and the full dynamical wall-crossing matrix
 carry additional information.
 \item The balanced function $R_\omega(s)$ is elliptic in $s$.
 Dividing by $R_0$ compares it with the multiplicative degeneration,
 and the quotient need not descend to the elliptic curve. For generic
 parameters the elliptic factor has simple zeros and poles.
 The square root used here exists in completed equivariant $K$-theory.
 We have made no choice of a global meromorphic square root on the curve.
 \item The shifted cocycle exists before setting the first central
 element to one. The correction on particle operators uses its Abelian
 specialization. The product identity \eqref{rp:correction:star} explains the
 failure of multiplicativity for the original product. This construction
 preserves the obstruction to a direct exchange by a single algebra
 automorphism found in Theorem~\ref{rp:miki:obs}.
\end{itemize}
\par\endgroup

%% file: sections/rep-hecke.tex
\subsection{Hecke correspondences and two Laumon integrals}\label{rep:hecke}
\begingroup
\newcommand{\C}{\mathbb C}
\newcommand{\Z}{\mathbb Z}
\newcommand{\D}{\mathsf D}
\newcommand{\U}{\mathcal U}
\newcommand{\Rot}{\mathcal S}
\newcommand{\F}{\mathcal F}
\newcommand{\EE}{\mathcal E}
\newcommand{\End}{\operatorname{End}}
\newcommand{\OO}{\mathcal O}
\newcommand{\TT}{\mathbb T}
\newcommand{\PP}{\mathbb P}
\newcommand{\Y}{\mathcal Y}
\newcommand{\pnt}{\epsilon}
Return to the fractional ideals of Section~\ref{rep:sheaves}.
We use its notation for the tautological quotient $W$, the classes
$v_\mu$ and the upper and lower Hecke moves. There are two natural
weights on the flags that compute a matrix entry. Tracking their
ratio explains why the branching polynomial and its transform can
be obtained from different insertions on the same finite Laumon
space.

\subsubsection{The rotation from Hecke correspondences}\label{rp:sheaves:miki}
The theta correction of Section~\ref{rep:correction} arises on the very same Grassmann
bundle. For an upper step with $S$ the selected subspace, define
\[
 C_I(X)=\prod_{i\in I,j\notin I} C(X_i/X_j),\qquad
 C(s)^2=\frac{B(ts)B(Qs/t)}{B(s)B(Qs)} .
\]
Thus $C_I$ is the restriction of a characteristic class of $S(W/S)^\vee$ with constant
term one. For each weight $s$ it takes the square root of the relative
elliptic genus of the pair of tangent weights $s^{-1},Qs$, with
insertion $\vartheta(w/t)/\vartheta(w)$, where
$\vartheta(w)=w^{-1/2}\theta(w)$. These are the tangent weights of
the relative cotangent bundle with fiber scaling $Q$ at the zero section.
For a lower step take $s$ from its own relative cotangent bundle.

\paragraph{A commuting set and the vacuum.}
Let $K_r$ be the upper rank-$r$ operation on point classes with the
additional insertion $C_I^{-1}$. In the ambient affine Grassmannian
let $O_\mu=GL_N(\OO)L_\mu$. Its cotangent character at $L_\mu$ is
\[
 \Omega_\mu=\sum_{i<j}\sum_{k=0}^{\mu_i-\mu_j-1}t^{j-i}Q^k .
\]
Indeed the orbit tangent consists of $z^k E_{ji}$ in this range
modulo the stabilizer. We use the smooth ambient orbit here, even
when the Springer fiber is singular. Put
\[
 J_\mu=\prod_{s\in\Omega_\mu} C(s)^{-1},\qquad
 g_\mu^\omega=t^{-n(\mu)}\prod_{s\in\Omega_\mu} h_+(s)^{-1}.
\]

\begin{lemma}\label{rp:sheaves:cyclic}
On $v_\mu$ the coefficient of the step $I$ in $K_r$ is
\[
 \frac{A_I^\omega(V)}{C_I(V)}
 = A_I^0(V)\frac{J_{\mu+e_I}}{J_\mu}.
\]
The operators $K_r$ commute. Their products
$K_N^{\lambda_N}\prod_{r<N}K_r^{\lambda_r-\lambda_{r+1}}v_0$,
indexed by all dominant signatures $\lambda$, form a topological basis.
\end{lemma}
\begin{proof}
For $i<j$ put $s=V_i/V_j$. Moving $i$ alone appends the factor
$C(s)^{-1}$ to $J$. Moving $j$ alone removes $C(s/Q)^{-1}$ and
hence multiplies $J$ by $C(1/s)$. The latter move also contributes
$R_\omega(1/s)/R_0(1/s)=C(1/s)^2$ to the ratio of strip coefficients.
Pairs moving together contribute one. This proves the formula.

On $J_\mu v_\mu$ the matrices are the ordinary vertical-strip
Pieri matrices of monic Macdonald polynomials $P_\mu^0(X;Q,t)$
\cite[Ch.~VI]{MacdonaldBook}. They represent multiplication by elementary
symmetric functions $e_r(X)$. Since $e_N$ is invertible and
the indicated Laurent monomials in the $e_r$ are a basis,
commutation and cyclicity follow.
\end{proof}

\subsubsection{The Fourier kernel and the Miki property}
Let $d_m'=\omega^m/(m(1-\omega^m))$ for $m>0$ and define the vacuum
factor by
\begin{equation}\label{rp:sheaves:vac}
 \log G(X)=\sum_{m>0}\frac{d_m'(1-t^m)(1+(Q/t)^m)}{2(Q^m-1)}
 \sum_{i\ne j}(X_i/X_j)^m .
\end{equation}
This is a tautological class. Explicitly, if
$\mathscr B(U)=\exp[-\sum_{m>0}d_m'(\Psi^m U+\Psi^m U^\vee)]$
then $\mathscr B(u)=B(u)$ on a line and
\[
 G(W)^2=\mathscr B\left(\frac{1-t}{1-Q}(\End W-N)\right).
\]
The expression uses Adams operations on rational characters, including
$\Psi^m((1-Q)^{-1})=(1-Q^m)^{-1}$. It requires no product over
an infinite-dimensional tangent space.

\begin{theorem}\label{rp:sheaves:transform}
There is a unique continuous isomorphism $\U_N$ from the point
module to the tautological module with
\[
 \U_N v_0=G(X)^{-1},\qquad \U_N K_r=e_r(X)\U_N .
\]
It implements the symmetrically dressed elliptic Miki automorphism
$\Rot_\omega$ of Section~\ref{rep:mirror} on these modules. More explicitly,
\begin{equation}\label{rp:sheaves:U}
 \U_N v_\mu=\frac{P_\mu^0(X)}{J_\mu G(X)},\qquad
 \U_N\rho_2(a)=\rho_3(\Rot_\omega a)\U_N .
\end{equation}
\end{theorem}

\begin{proof}
Lemma~\ref{rp:sheaves:cyclic} proves existence, uniqueness and the first formula.
For the second assertion recall the transport of \cite[\S2.5]{RepKO}
in the symmetric gauge of Section~\ref{rep:mirror}. At level $(0,0)$ its
dressing $\F$ fixes $p_m$ and sends $y^+(w)$ to $L(w)\ell^+(w)$
and $y^-(w)$ to $\ell^-(w)L(w)$, with $\ell^\pm$ the normalized
trigonometric roots and
\[
 L(w)=\exp\!\left[-\tfrac12\sum_{m>0}d_m'
 (t^m+(Q/t)^m-1-Q^m)
 (w^mp_{-m}+Q^{-m}w^{-m}p_m-1-Q^{-m})\right].
\]
The rotation is $\Rot_\omega=\F^{-1}\Rot_0\F$, where $\Rot_0$
cycles $p_1,\ell^-_0,p_{-1},\ell^+_0$ in that order.

On an upper point edge $w=V_i$, $L$ is evaluated at $Q_iV$.
The self terms cancel and $L=\prod_{j\ne i}C(V_i/V_j)$.
The reverse uses the identical factor. Consequently
$\rho_2(\F^{-1}\ell^+_0)=K_1$ and the other root is the corresponding
corrected lower move. In the basis $J_\mu v_\mu$ these are the two
trigonometric Pieri rules for $\sum X_i^{\pm1}$, using
$A_i^-(V)=\prod_{j>i}R_\omega(V_j/V_i)$ for the lower rule.

On the tautological space, expanding \eqref{rp:sheaves:vac} gives
\begin{equation}\label{rp:sheaves:shiftg}
 \frac{G(Q_I X)}{G(X)}
 =\prod_{i\in I,j\notin I}\frac{h_+(X_i/X_j;\omega)}
 {h_+(X_i/X_j;0)\,C(X_i/X_j)}.
\end{equation}
Indeed the logarithm of $h_+(s;\omega)/h_+(s;0)$ is
$\sum_{m>0}d_m'((1-t^m)s^m+(1-t^{-m})s^{-m})$.
Subtracting $\log C(s)$ gives the difference of the two ordered
summands in \eqref{rp:sheaves:vac} under $s\mapsto Qs$. The inverted edge uses
$h_-(s)=t^{-1}h_+(1/s)$. Thus after applying $\F^{-1}$ the
tautological action is the trigonometric one conjugated by $G^{-1}$.
The Macdonald eigenvalue equation and its inverse-shift companion
identify $p_1,p_{-1}$ on the point side with these two root zero
modes on the function side. Together with the two Pieri rules this
checks the four generators, proving \eqref{rp:sheaves:U}.
\end{proof}

\paragraph{A formula on a whole finite stage.}
Write $V_0=(t^{N-1},\dots,1)$. For a coherent class $\beta$ on a
finite stage $Y\subset\Y$ the transform can be obtained without
choosing point representatives. For any signature $\nu$ one has
\begin{equation}\label{rp:sheaves:moment}
 (\U_N\beta)(V_\nu)=\frac{G(V_0)g_\nu^0}{G(V_\nu)}
 \chi_{\TT}\!\left(Y,\beta\otimes\frac{P_\nu^0(W)}{G(W)}\right) .
\end{equation}
Here $\chi_{\TT}$ is the equivariant coherent pushforward in the
Tate chart. This is the pairing with a tautological class on a
projective moduli space. The formula is compatible with all changes
of bounds by the projection formula.

To verify it, apply \eqref{rp:sheaves:shiftg} for each pair through its successive
gap values. This gives $G(V_\mu)/G(V_0)=J_\mu g_\mu^0/g_\mu^\omega$.
On $\pnt_\mu=g_\mu^\omega v_\mu$ the transform therefore has kernel
\[
 \frac{G(V_0)}{G(V_\mu)G(V_\nu)}
 \frac{P_\mu^0(V_\nu)}{P_\mu^0(V_0)} .
\]
It is symmetric by Macdonald evaluation symmetry, since
$P_\mu^0(V_0)=1/g_\mu^0$. This proves \eqref{rp:sheaves:moment} by concentration.
The values determine a unique symmetric Laurent series coefficientwise
by density. Existence is already supplied by \eqref{rp:sheaves:U}.

\paragraph{What happens to the Hamiltonians.}
The $r$th elementary symmetric class of $W$ rotates to
$G^{-1}\D_r(0)G$. The normalized KS current therefore rotates to
\[
 G^{-1}\frac{\prod_i\theta(uY_i)}{[u^0]\prod_i\theta(uY_i)}G,
\]
where the trigonometric Cherednik operators $Y_i$ are normalized
by $e_r(Y)=\D_r(0)$ on symmetric polynomials. Restoring the factor $C_I$ in every term gives
$\D_r(\omega)$ by \eqref{rp:sheaves:shiftg}. This restoration is the operation
$\EE$ of Section~\ref{rep:correction}. Thus the ordinary elliptic Hamiltonians come from
the original Hecke correspondences. The Miki rotation itself uses
the corrected correspondences of Lemma~\ref{rp:sheaves:cyclic}.

\subsubsection{Two integrals on the same finite Laumon spaces}\label{rp:sheaves:integ}
The Fourier kernel has another construction which also recovers
the original wave. Use based flags of subsheaves on $\PP^1$,
\[
 E_1\subset\cdots\subset E_{N-1}\subset E_N=\OO_{\PP^1}^{\oplus N},
 \qquad \operatorname{rk}E_i=i,\quad\deg E_i=-d_i .
\]
Here $\OO_{\PP^1}$ denotes the structure sheaf. The flags are subbundles
at infinity with a prescribed coordinate flag there. We denote the
moduli space by $\mathcal L_{\mathbf d}$. Use weight $Q$ for the
coordinate function in this vertex calculation, the inverse of
the weight used on the lattice disk. Write
\[
 s=t/Q,\quad A_a=t^{a-1}Q^{\mu_{N+1-a}},\qquad
 \Phi_\omega(w)=\frac{\theta(sw)}{\theta(w)},\qquad
 C_\mu(X)=\prod_{a=1}^N X_a^{\mu_{N+1-a}} .
\]
The framing $A_a$ lists the roots of $W_\mu$ in reverse order.
For a sum of characters use the product of $\Phi_\omega$ on its
weights. With all weights taken from the cotangent space, the
localization formula for the vertex is
\begin{equation}\label{rp:sheaves:vertex}
 C_\mu(X)\sum_{\mathbf d\ge0}
 \prod_{i<N}\left(\frac{X_i}{sX_{i+1}}\right)^{d_i}
 \sum_{F\in\mathcal L_{\mathbf d}^{T}}\Phi_\omega(T_F^*\mathcal L_{\mathbf d}).
\end{equation}
Here $T$ is the full framing and rotation torus.
Localize at independent framings first. The displayed specialization
is taken after cancellation. Compare the elliptic lift in \cite{LaumonELS},
the branching polynomials in \cite{QUpMMZ} and Theorem~\ref{thm:dual-all-rank-pieri}, and the trigonometric
terminating vertex in \cite{QLowADHM}.

\paragraph{Two particles.}
For $\mu=(a,b)$ put $m=a-b$. The cotangent at degree $d$ has
character $(1+A_1/A_2)\sum_{k=1}^d Q^k$. Consequently \eqref{rp:sheaves:vertex}
equals
\[
 X_1^bX_2^a\sum_{d=0}^{m}
 \left(\frac{QX_1}{tX_2}\right)^d
 \frac{(t;Q,\omega)_d(Q^{-m};Q,\omega)_d}
 {(Q;Q,\omega)_d(t^{-1}Q^{1-m};Q,\omega)_d},
 \qquad (u;Q,\omega)_d=\prod_{k=0}^{d-1}\theta(uQ^k).
\]
The numerator vanishes for $d>m$. For $(a,b)=(2,0)$ the middle
coefficient is $\theta(Q^2)\theta(t)/(\theta(Q)\theta(Qt))$.
It differs generically from the Macdonald coefficient at $\omega=0$.

\begin{theorem}\label{rp:sheaves:laumon}
For every $N$, \eqref{rp:sheaves:vertex} equals the monic oval 2 wave $P_\mu^\omega$.
Insert the single multiplicative class
\[
 \prod_{w\in T^*\mathcal L_{\mathbf d}}\frac{B(w)}{B(sw)}
\]
into the same integral. The result is $P_\mu^0$. Multiplication by
$(J_\mu G(X))^{-1}$ then gives the kernel \eqref{rp:sheaves:U} on $v_\mu$.
\end{theorem}

\begin{proof}
A fixed flag has summands $A_a z^{d_{ia}}\OO$ near zero, with
$d_i=\sum_{a\le i}d_{ia}$, $d_{ia}\ge d_{i+1,a}$ and $d_{Na}=0$.
Let $W_i=\sum_{a\le i}A_aQ^{d_{ia}}$, and $W_i^0$ its degree-zero
version. The dual of the tangent formula of \cite[Prop.~2.18(a)]{LaumonBF}
is the finite character
\begin{equation}\label{rp:sheaves:tan}
 T_F^*\mathcal L_{\mathbf d}=
 \sum_{i<N}\frac{W_i(W_{i+1}-W_i)^\vee
        -W_i^0(W_{i+1}^0-W_i^0)^\vee}{1-Q^{-1}}.
\end{equation}
The quotient denotes signed finite geometric sums. Put
$\lambda^n_a=\mu_{N-n+a}+D_{na}$, where $D_{na}=d_{n,n+1-a}$.
Thus $\lambda^N=\mu$. For adjacent rows write the reversed entries
of $W_n,W_{n+1}$ as $U_a=t^{n-a}Q^{\lambda^n_a}$ and
$V_a=t^{n+1-a}Q^{\lambda^{n+1}_a}$, respectively.

Take $f(Qv)/f(v)=\theta(Qv)/\theta(tv)$ and abbreviate
$[f(v)]=f(v)/f(v^0)$, with $v^0$ evaluated at degree zero.
Multiplicativity gives
$\Phi_\omega((v-v^0)/(1-Q^{-1}))=1/[f(v)]$.
The $n$th factor in \eqref{rp:sheaves:tan} therefore contributes
\[
 \frac{\prod_{a,b\le n}[f(U_a/U_b)]}
 {\prod_{a\le n,\,b\le n+1}[f(U_a/V_b)]}.
\]
If $v/v^0=Q^k$, theta inversion gives
$[f(v)]=s^{-k}[f(1/(tv))]$. Invert the terms $a>b$ above the
fraction bar and $a\ge b$ below. Counting appearances gives the power
$\sum_{a=1}^n(n+1-a)(D_{na}-D_{n+1,a})$ of $s$. It sums to
$\sum_{i<N}d_i$ over the rows. The inverted numerator terms provide
the upper-row numerator of the preceding branch. The last row has
zero degrees. After canceling the degree-zero values the result is
\[
 s^{\sum d_i}\prod_{n=1}^{N-1} C(\lambda^{n+1},\lambda^n),\qquad
 C(\lambda^{n+1},\lambda^n)=
 \prod_{1\le a\le b\le n}
 \frac{f(U_a/U_b) f(V_a/(tV_{b+1}))}
 {f(V_a/(tU_b))f(U_a/V_{b+1})}.
\]
Here the two-argument $C$ is the branching coefficient of Theorem~\ref{thm:dual-all-rank-pieri}.
At degree zero $U_a=V_{a+1}$, giving one. The lower bounds
$\lambda^n_a\ge\lambda^{n+1}_{a+1}$ hold by the degree inequalities.
To test the upper bounds, pair the diagonal factors before
specializing the framing. Indeed, on a later row both the numerator
and the denominator can have a pole. Put
$d=\lambda^n_a-\lambda^{n+1}_{a+1}\geq0$ and $u=V_a/(tU_a)$.
The recurrence for $f$ gives the entire diagonal factor as
\[
 \frac{f(1)f(V_a/(tV_{a+1}))}{f(V_a/(tU_a))f(U_a/V_{a+1})}
 =\frac{f(1)}{f(Q^d)}
   \prod_{j=0}^{d-1}\frac{\theta(Q^{j+1}u)}{\theta(tQ^j u)} .
\]
Since $u$ is a power of $Q$, this expression is regular for generic
$Q,t$ on every row. Read the rows from the top. At the first
failure of $\lambda^n_a\leq\lambda^{n+1}_a$, the upper row is
weakly decreasing. Hence $u=Q^{-\ell}$ with
$1\leq\ell=\lambda^n_a-\lambda^{n+1}_a\leq d$, and the factor
with $j=\ell-1$ vanishes. The off-diagonal arguments have strictly
positive $t$ exponent. Thus no later row cancels this zero, and
only interlacing flags contribute.

The monomial in \eqref{rp:sheaves:vertex} after canceling $s$ is
$\prod_n X_n^{|\lambda^n|-|\lambda^{n-1}|}$, with $\lambda^0$
empty. This is the branching expansion in reversed variable order,
equal to $P_\mu^\omega$ by symmetry. The inserted class is a unit
and changes each $\Phi_\omega(w)$ to $\Phi_0(w)$ even at the
vanishing terms. Apply Theorem~\ref{rp:sheaves:transform}.
\end{proof}

\subsubsection{Descent and the meaning of polarization}\label{rp:sheaves:global}
Fix complex lifts with $0<|\omega|<1$ away from resonance, and put
$E=\C^\times/\omega^\Z$. The following meromorphic calculations
concern finite operators and use $\theta(\omega s)=-s^{-1}\theta(s)$.

\paragraph{The original coefficients.}
For $a_I(X)=\prod_{i\in I,j\notin I}h_+(X_i/X_j)$, $|I|=r$, one has
\[
 \frac{a_I(X_1,\ldots,\omega X_k,\ldots,X_N)}{a_I(X)}
   =\begin{cases}t^{r-N}&k\in I,\\ t^r&k\notin I.\end{cases}
\]
Thus the scalar formulas in symmetric coordinates require a
trivialization. On the lifted Picard base let
$F(\omega_k X,\xi)=\xi_k F(X,\xi)$, with $\omega_k$ denoting
multiplication of coordinate $k$ by $\omega$. A term $a(X)T_I$
with constant deck multipliers $c_k$ acts by
\[
 F(X,\xi)\longmapsto a(X)F(Q_I X,c^{-1}\xi).
\]
It preserves the stated law and compositions multiply the shifts
of $\xi$. This works for Laurent insertions as well. It keeps the
dual parameters lifted and does not justify arbitrary infinite sums.

\paragraph{An ordered elliptic realization.}
For $|Q|<1$ use $\Gamma(Qu;\omega,Q)=\theta(u)\Gamma(u;\omega,Q)$.
On logarithmic lifts conjugate by
\[
 H(X)=\prod_i X_i^{(i-1)\log t/\log Q}
       \prod_{i<j}\frac{\Gamma(tX_i/X_j;\omega,Q)}
                         {\Gamma(X_i/X_j;\omega,Q)} .
\]
Choose lifts along the lattice by successive $Q$-shifts. Then
$H(V_\mu)/H(V_0)=1/g_\mu^\omega$. In $H\rho_3 H^{-1}$ the two
root zero modes become
\begin{equation}\label{rp:sheaves:order}
 \sum_i\prod_{j<i}R_\omega(X_i/X_j)\,T_i,\qquad
 \sum_i\prod_{j>i}R_\omega(X_j/X_i)\,T_i^{-1}.
\end{equation}
In the forward shift the $j>i$ factors cancel. Each
$j<i$ gives $t^{-1}h_+(s)h_+(1/(Qs))=R_\omega(s)$.
The backward shift reverses the roles. For arbitrary $r$,
\[
 H\D_r(\omega)H^{-1}=\sum_{|I|=r}
 \prod_{\substack{j<i\\ i\in I,\ j\notin I}} R_\omega(X_i/X_j)T_I .
\]
The $t$-power cancels since $\sum_{i\in I}(i-1)$ counts exactly the
indicated pairs and the pairs internal to $I$. These coefficients are
meromorphic functions on the ordered $E^N$. At $X=V_\mu$
they give exactly the transpose of the orbital formulas \eqref{rp:sheaves:waves}.
The gauge itself need only exist on the cover.

\paragraph{A global mixed relation.}
Multiply the summands in \eqref{rp:sheaves:order} by meromorphic tests
$f(X_i)$ and $g(X_i/Q)$ on $E$, calling the results $Y^-(f),Y^+(g)$.
Set $\Psi(w)=\prod_iR_\omega(w/X_i)$ and
$c=\operatorname{Res}_{s=1}R_\omega(s)\,ds/s$. At distinct poles
avoiding the test poles,
\[
 [Y^-(f),Y^+(g)]=
 \frac1c\sum_{w_0\in\{X_i,X_i/Q\}_{i=1}^N}
 \operatorname{Res}_{w=w_0} f(w)g(w)\Psi(w)\frac{dw}{w}.
\]
Indeed the distinct-index moves cancel by inspecting their shared
pair. The two returning moves have products $\prod_{j\ne i}R_\omega(X_i/X_j)$
and $\prod_{j\ne i}R_\omega(X_j/X_i)$. Inversion
$s\mapsto1/(Qs)$ exchanges the two poles with opposite residues.

\paragraph{The parameter line on the point side.}
If $Q,t$ also vary on elliptic curves, $R_\omega(s)$ for
$s=t^aQ^b$ transforms by $t$ under $Q\mapsto\omega Q$ and by
$Q/(\omega t^2)$ under $t\mapsto\omega t$. These are independent of
$a,b$ since $R_\omega$ is elliptic in its argument. Let $\mathscr L$
be the line with these multipliers, represented by
$\theta(t)\theta(Q/t)/\theta(Q)$. Give component $\mu$ the line
$\mathscr L^{n(\mu)}$. Then $y^+_0$ has degree zero and $y^-_0$
has degree $N-1$, since $A_i^+$ and $A_i^-$ contain $i-1$ and
$N-i$ factors, respectively. This description allows meromorphic
poles and is read at generic parameters on each finite stage.

\paragraph{Which polarization changes.}
In the sense of quantization, Theorem~\ref{rp:sheaves:transform} implements
a change between two polarizations. An upper Hecke operation becomes
multiplication by an exterior power of $W$. The opposite exchange
uses the rotated Cartan. In the sense of elliptic stable envelopes,
changing $T^{1/2}$ alone changes Thom data and translates K\"ahler
parameters \cite[eq.~(37), \S3.3.7]{IntroAO}. Such a twist on the same
fixed components preserves their support. Here the vacuum is sent
to $1/G$, which is nonzero at every generic lattice point.
On the universal root base, a transformation linear over the $X$
parameters also commutes with $p_1(X)=\sum_i X_i$, whereas
\[
 [G^{-1}\D_1(0)G,p_1(X)]
 =(Q-1)\sum_i X_i\prod_{j\ne i}
 \frac{1-tX_i/X_j}{1-X_i/X_j}\frac{G(Q_iX)}{G(X)}\,T_i\ne0 .
\]
Thus a change of the half tangent bundle alone cannot implement
this Fourier exchange. The geometric operation which supplies it is
the transform of Sections~\ref{rp:sheaves:miki}--\ref{rp:sheaves:integ}, equivalently the
characteristic-class integral \eqref{rp:sheaves:moment}.

\paragraph{Scope.}
Both eDIM actions are obtained in arbitrary particle number from
the same elementary modifications. The full algebra calculation is
on the localized Tate chart. Equations \eqref{rp:sheaves:order} and the residue
formula give global meromorphic operators on an ordered product.
Individual $p_m$ and Laurent current modes still need choices of
lifts. Also $G$ and $J_\mu$ use formal square roots. We have not
constructed an equivalence of derived categories or an action of
the complete mode algebra on a single untwisted global elliptic
cohomology sheaf. The construction concerns the two boundaries
of the KS system. The finite Laumon integral computes a kernel,
without making the whole affine Laumon cohomology into this module.
\par\endgroup

%% file: sections/rep-kernel.tex
\subsection{The Fourier-Mukai kernel on finite Springer stages}\label{rep:mukai}
\begingroup
\newcommand{\C}{\mathbb C}
\newcommand{\Z}{\mathbb Z}
\newcommand{\K}{\mathbb K}
\newcommand{\D}{\mathsf D}
\newcommand{\Hh}{\mathcal H}
\newcommand{\U}{\mathcal U}
\newcommand{\Rot}{\mathcal S}
\newcommand{\OO}{\mathcal O}
\newcommand{\TT}{\mathbb T}
\newcommand{\PP}{\mathbb P}
\newcommand{\Y}{\mathcal Y}
\newcommand{\pnt}{\epsilon}
\newcommand{\cK}{\mathcal K}
\newcommand{\cP}{\mathcal P}
\newcommand{\Hom}{\operatorname{Hom}}
\newcommand{\cL}{\mathscr L}
\newcommand{\cN}{\mathcal N}
\newcommand{\fm}{\operatorname{FM}}
\newcommand{\cB}{\mathscr B}
\newcommand{\kk}{\mathbf k}
\newcommand{\tht}{\theta_\omega}

\noindent
The finite Laumon kernel has two geometric realizations.
First, interpolation Macdonald polynomials give a compatible
correspondence on products of projective pieces of the affine Springer
fiber. This is an identity in equivariant operational $K$-theory with
generic coefficients, completed in $\omega$. Second, the determinants
of a Laumon flag specify points of a dual Abelian variety. The
Poincar\'e transform of these points gives a global kernel with one
line for each character. With the lifts fixed, holonomy recovers every matrix entry on the Springer fiber.
A single line on the compact particle torus cannot carry even the
vacuum and the first excited wave in their given normalization.

\subsubsection{The double line and the first obstruction}
Let $E=\C^\times/\omega^\Z$, $0<|\omega|<1$, and work with generic
lifts $Q,t$. For formal statements use $\K=\C(Q,t)$ and complete in
$\omega$. Write $\tht(z)=(z;\omega)_\infty(\omega/z;\omega)_\infty$.
We compare the two boundaries using $\omega$ for the elliptic
parameter that survives in each. The multiple curve carrying the
sheaves and the elliptic curve $E$ play different roles.

On $R_2=\C[[z]][y]/(y^2)$ take weights $Q^{-1},t$ on $z,y$.
The fixed fractional ideals are
\[
 L_{a,b}=\C[[z]]z^{-a}y\oplus\C[[z]]z^{-b},\qquad
 V_{a,b}=(tQ^a,Q^b),\quad a\ge b .
\]
Write $v_{a,b}$ for the normalized point state of Section~\ref{rep:sheaves}. The
symmetric Miki transform constructed there is
\[
 \U_2v_{a,b}=\frac{P^0_{(a,b)}(X;Q,t)}{J_{a,b}G(X)}.
\]
Here $P^0$ is monic Macdonald. The units $J,G$ are recalled in
Section~\ref{rp:mukai:general}. In particular
\[
 \frac{\U_2v_{1,0}}{\U_2v_{0,0}}=\frac{X_1+X_2}{J_{1,0}} .
\]
This quotient of two proposed sections of one line on $E^2$ must be
invariant under $X_1\mapsto\omega X_1$. It is not. Even if distinct
holomorphic lines are allowed, in nonsingular cover frames their
relative divisor must be invariant. The zero $X_1=-X_2$ moves.
A common vacuum gauge or a change of Poincar\'e trivialization
cannot repair the divisor.

For $N\ge2$ the same argument uses $\sum_i X_i$. It survives
restriction to the centered torus by shifting two coordinates
by $\omega$ and $\omega^{-1}$.

\subsubsection{The finite Laumon kernel for two particles}\label{rep:doublekernel}
Let $m=a-b$ and write $(u;Q)_d=\prod_{k=0}^{d-1}(1-uQ^k)$.
For the based line $E_1\subset E_2$ of degree $-d$, the framing
weights are $A_1=Q^b,A_2=tQ^a$. Use weight $Q$ for the Laumon
coordinate function. The cotangent character is
$(1+A_1/A_2)\sum_{k=1}^d Q^k$ \cite{LaumonBF}. Put $s=t/Q$. The
elliptic genus uses $\tht(sw)/\tht(w)$ on each weight $w$
and $s^{-d}$ in the degree variable. Inserting
\begin{equation}\label{rp:mukai:insert}
 \prod_{w\in T^*}\frac{B(w)}{B(sw)},\qquad
 B(w)=\frac{\tht(w)}{1-w},
\end{equation}
changes these factors to $(1-sw)/(1-w)$. Cancel first on the
cover. The resulting coefficients are
\[
 c_d=(Q/t)^d
 \frac{(t;Q)_d(Q^{-m};Q)_d}{(Q;Q)_d(t^{-1}Q^{1-m};Q)_d},
 \qquad 0\le d\le m .
\]
The factor at $d=m+1$ vanishes. Thus the numerator of the
transform is $\sum_{d=0}^m c_d X_1^{b+d}X_2^{a-d}$.

\paragraph{The dual support comes from the flag.}
The two line characters
\[
 E_1|_0,\qquad t^{-1}\det(E_2|_0)/\det(E_1|_0)
\]
are $Q^{b+d}$ and $Q^{a-d}$. Identify $E$ with its dual, with
the convention that $\cL_u$ has factor $u^{-1}$ around
$x\mapsto\omega x$. Let $\cP$ be the normalized Poincar\'e line on
$E^2\times\widehat E^2$. On the dual torus form the weighted class
\[
 \sum_{d=0}^m c_d
 [\kk_{([Q^{b+d}],[Q^{a-d}])}].
\]
Its covariant Fourier-Mukai transform is
\[
 \sum_{d=0}^m c_d
 [\cL_{Q^{b+d}}\boxtimes\cL_{Q^{a-d}}] .
\]
The coefficients lie in the fraction field of the character ring.
For $(a,b)=(1,0)$ the two lines are $\cL_Q\boxtimes\OO$ and
$\OO\boxtimes\cL_Q$. For $(2,0)$ the central line is
$\cL_Q\boxtimes\cL_Q$ with coefficient $(1+Q)(1-t)/(1-Qt)$.
These formulas give the numerator. The normalization by $J$ and $G$
is performed in the graded algebra of Section~\ref{rp:mukai:fm}. We retain
the support category throughout.

\subsubsection{The kernel on the first Springer stage}
Let $Y_{a,b}$ denote the projective scheme of lattices
$z^a R_N\subset L\subset z^{-b}R_N$ stable under $z,y$, for
$a,b\ge0$. In this section take $N=2$ and $Y_{0,1}$. The three
signatures are $(0,0),(1,0),(1,1)$, in that order. The rank-two
bundle $W=L/zL$ restricts to $V_\mu$. Write $W_1,W_2$ for its
pullbacks from the two copies of $Y_{0,1}$. Define
\[
 I_1(X)=X_1+X_2-1-t,\qquad
 I_{11}(X)=(X_1-1)(X_2-1).
\]
Symmetric Laurent polynomials are evaluated on bundles by exterior
powers. The normalized Macdonald evaluation matrix is the restriction
of the following class on the product.
\begin{equation}\label{rp:mukai:firstbox}
 1+\frac{I_1(W_1)I_1(W_2)}{t(Q-1)(1+t)}
 +\frac{I_{11}(W_1)I_{11}(W_2)}{t(tQ-1)(Q-1)} .
\end{equation}
Indeed the matrix and determinant are
\[
 \begin{pmatrix}
 1&1&1\\
 1&(1+tQ)/(1+t)&Q\\
 1&Q&Q^2
 \end{pmatrix},\qquad
 \frac{(Q-1)^2(tQ-1)}{1+t}.
\]
To obtain the symmetric kernel on point pushforwards multiply
\eqref{rp:mukai:firstbox} by $G(V_0)/(G(W_1)G(W_2))$. This inserts the two
identical boundary factors. Section~\ref{rp:mukai:general} gives the proof.

\paragraph{Why a single pullback from an Abelian variety cannot suffice.}
Already in $Y_{0,2}$ the fixed points $(2,0)$ and $(1,1)$ lie on a
projective line. Starting at $L_{1,0}$ add a line in the span of
the classes of $z^{-2}y$ and $z^{-1}$. Every choice is invariant.
Any morphism of this projective line to an Abelian variety is
constant. Consequently an ordinary Poincar\'e pullback through
such morphisms cannot distinguish the two endpoints in a fixed
column. Independent row and column rescalings drop out on dividing
by the vacuum row and column. Yet for column $(1,0)$ the difference
of the normalized entries is
\[
 \frac{1+tQ^2-Q(1+t)}{1+t}
 =\frac{(Q-1)(tQ-1)}{1+t}\ne0 .
\]
This argument applies to pullbacks by ordinary maps of the
underlying varieties, with a fixed linearization. Tautological
equivariant classes can distinguish the points. They are exactly
what occurs in \eqref{rp:mukai:firstbox}.

\subsubsection{A compatible kernel in arbitrary rank}\label{rp:mukai:general}
Let $R_N=\C[[z]][y]/(y^N)$ and $\Y=\bigcup_{a,b\ge0}Y_{a,b}$.
This is the affine Springer fiber for a regular nilpotent element
\cite[Remarks 3.7--3.8]{RepGK}. The rank-$N$ bundle $W=L/zL$ at
$L_\mu=\bigoplus_i\C[[z]] z^{-\mu_i}y^{N-i}$ has weights
$V_\mu=(t^{N-i}Q^{\mu_i})_{i=1}^N$. The fixed points of $Y_{a,b}$
are the signatures $b\ge\mu_1\ge\cdots\ge\mu_N\ge-a$.
Denote by $\pnt_\mu$ the pushforward of a point and set
\[
 h(u)=\frac{\tht(tu)}{\tht(u)},\quad
 R_\omega(u)=\frac{\tht(tu)\tht(Qu/t)}{\tht(u)\tht(Qu)},\quad
 C(u)=\sqrt{R_\omega(u)/R_0(u)}.
\]
Cancel the trigonometric factors first. All square roots start at one.
With $\Omega_\mu$ the multiset of $t^{j-i}Q^k$ for $i<j$,
$0\le k<\mu_i-\mu_j$, the normalizations of Section~\ref{rep:sheaves} are
\begin{align*}
 J_\mu&=\prod_{u\in\Omega_\mu}C(u)^{-1},\qquad
 g_\mu^\omega=t^{-\sum_i(i-1)\mu_i}\prod_{u\in\Omega_\mu}h(u)^{-1},
 \qquad v_\mu=\pnt_\mu/g_\mu^\omega,\\
 \log G(X)&=\sum_{m>0}\frac{\omega^m(1-t^m)(1+(Q/t)^m)}
 {2m(1-\omega^m)(Q^m-1)}\sum_{i\ne j}(X_i/X_j)^m .
\end{align*}
The input is the level-$(0,0)$ Miki intertwiner in the symmetric dressing
Sections~\ref{rep:mirror} and~\ref{rep:hecke}, using the transport of \cite[\S2.5]{RepKO}. It takes the form
\begin{equation}\label{rp:mukai:two}
 \U_N v_\mu=\frac{P_\mu^0(X)}{J_\mu G(X)},\qquad
 \U_N\pnt_\mu=\frac{G(V_0)}{G(V_\mu)G(X)}\,\cN_\mu(X),\quad
 \cN_\mu(X)=\frac{P_\mu^0(X)}{P_\mu^0(V_0)}.
\end{equation}
The second formula follows from
$G(V_\mu)/G(V_0)=J_\mu g_\mu^0/g_\mu^\omega$
by telescoping along the gaps, and $g_\mu^0P_\mu^0(V_0)=1$.
Negative signatures are treated by determinant twists.

\paragraph{Interpolation.}
Let $I_\lambda$ have top homogeneous part $P_\lambda^0$ and
vanish at $V_\rho$ unless $\lambda\subseteq\rho$, for partitions
of length at most $N$. Put $h_\lambda=I_\lambda(V_\lambda)P_\lambda^0(V_0)$.
Okounkov's binomial theorem \cite[eqs.~(17), (21), (22)]{RepO} gives
\begin{equation}\label{rp:mukai:binomial}
 \cN_\mu(X)=
 \sum_{\lambda\subseteq\mu}\frac{I_\lambda(V_\mu)I_\lambda(X)}{h_\lambda}
 \qquad(\mu_N\ge0).
\end{equation}
The extra vanishing truncates the expansion on each stage.
Only scalar interpolation denominators are displayed. We use the
coefficient field throughout.

Here $-a\le\mu_N\le\mu_1\le b$ and
$-c\le\nu_N\le\nu_1\le d$. Over $\K=\mathbb C(Q,t)$ we may invert
the nonzero interpolation factors $h_\lambda$ and the moving Euler
factors $1-Q^it^j$ for $(i,j)\ne(0,0)$. The series $G$ is a unit
at $\omega=0$. The two projections from a product of stages are
proper, so contraction against a coherent class has proper support.

\begin{theorem}\label{rp:mukai:stage}
On $Y_{a,b}\times Y_{c,d}$ write $M=\min(a+b,c+d)$ and
$D(W)=\det W/\det V_0$. Form the operational class
\begin{align}
 \cK_{a,b;c,d}
 &=\frac{G(V_0)Q^{-Nac}D(W_1)^{-c}D(W_2)^{-a}}
 {G(W_1)G(W_2)}\notag\\[-2pt]
 &\hspace{10mm}\cdot
 \sum_{\lambda\subseteq(M^N)}
 \frac{I_\lambda(Q^a W_1) I_\lambda(Q^c W_2)}{h_\lambda}.
 \label{rp:mukai:stagekernel}
\end{align}
Use equivariant operational $K$-theory with coefficients in
$\K[[\omega]]$, coefficientwise. The classes restrict compatibly,
are symmetric on interchanging the factors, and induce the transform
\eqref{rp:mukai:two} from point pushforwards to tautological restrictions.
For identical stages the transform is invertible after localization.
\end{theorem}
\begin{proof}
At $(\mu,\nu)$ apply \eqref{rp:mukai:binomial} to
$\mu+a(1,\ldots,1)$ and $X=Q^c V_\nu$. The summands outside the
smaller rectangle vanish by one of the evaluations. Homogeneity
and determinant translation multiply $\cN_\mu(V_\nu)$ by
$Q^{c|\mu|+a|\nu|+Nac}$. The prefactor removes precisely this power.
Thus the restriction is
\[
 K_{\mu\nu}=\frac{G(V_0)}{G(V_\mu)G(V_\nu)}\cN_\mu(V_\nu).
\]
It is symmetric and independent of the bounds. The schemes are
projective, so restriction to fixed points is injective in
operational $K$-theory \cite[Thm.~8.1]{RepAGP}. Clear common scalar
denominators at each order. This proves compatibility as classes,
including on singular stages.

For an external sum $\sum_j A_j\boxtimes B_j$ define the action by
$\beta\mapsto\sum_j\chi_{\TT}(Y_{a,b},\beta\otimes A_j)B_j$
on equivariant coherent classes. This contracts a perfect factor
against $\beta$. For $\beta=\pnt_\mu$ it gives exactly the stated row.
After concentration the rows determine the map.

For $Y_{0,b}$ put $L_{\mu\lambda}=I_\lambda(V_\mu)$.
In a linear extension of containment, $L$ is triangular. The matrix
without its two vacuum factors equals
$L\operatorname{diag}(h_\lambda^{-1})L^{\mathsf T}$, with determinant
\[
 \prod_{\lambda\subseteq(b^N)}
 \frac{I_\lambda(V_\lambda)}{P_\lambda^0(V_0)}\ne0.
\]
All other factors for identical stages are invertible diagonal
matrices and a scalar after translation of the labels.
\end{proof}

\paragraph{Integral kernels at finite order.}
Fix the bounds and an order $l$ in $\omega$. In \eqref{rp:mukai:stagekernel}
clear the finitely many scalar denominators through that order by
one nonzero integral Laurent polynomial in $Q,t$. Each coefficient
then has a representative by a perfect equivariant complex. Indeed
it is an integral polynomial in tensor and exterior powers of
$W_i,W_i^\vee$ and characters. Represent positive terms in degree
zero and negative terms in degree one. The external products define
ordinary integral transforms on the projective stages. This gives
a lift of the cleared classes, without canonical differentials or
compatibility of complexes as the bounds grow.

\subsubsection{Hecke identities and inversion}
Write $T_I$ for multiplication of the roots in $I$ by $Q$ in the
argument of a function. The corrected upper correspondence on
tautological functions is
\begin{equation}\label{rp:mukai:corr}
 \widetilde{\D}_r=t^{\binom r2}\sum_{|I|=r}
 \prod_{i\in I,j\notin I}\frac{h(X_i/X_j)}{C(X_i/X_j)}\,T_I
 =G^{-1}\D_r(0)G.
\end{equation}
Here $\D_r(0)$ is the trigonometric Macdonald operator with
$h_0(s)=(1-ts)/(1-s)$. The equality follows by expanding $\log G$
under the shift. Geometrically the weight $h$ comes from imposing
$y$-invariance on an $r$-plane in $W$. The weight $C^{-1}$ is the
inverse square root of the relative genus on the cotangent directions
of that Grassmannian (Section~\ref{rp:sheaves:miki}). Let $K_r$ denote the corresponding
operation on point pushforwards.

\begin{corollary}
With enough room for one modification on the relevant factor, the
compatible kernels satisfy the two identities
\[
 \widetilde{\D}^{(1)}_r\cK=e_r(W_2)\cK,\qquad
 \widetilde{\D}^{(2)}_r\cK=e_r(W_1)\cK .
\]
In particular $\U_N K_r=e_r(X)\U_N$.
\end{corollary}
\begin{proof}
Use the larger stage for the modified argument and restrict the
output to the original stage. On fixed pairs the two equalities are
the ordinary Macdonald equations and evaluation symmetry.
At a partition wall forbidden subsets have zero coefficient.
Acting on the tautological expression by the corrected Grassmann
integral in Section~\ref{rp:sheaves:miki} again gives an operational class. Injectivity on
complete stages proves the two equalities. Dualizing the first
against a coherent class proves the last formula.
\end{proof}

\paragraph{Inverse on a rectangle.}
On $Y_{0,b}$ define
$f_\lambda=I_\lambda(W)/G(W)$ and
$\beta_\lambda=\U_N^{-1}f_\lambda$ using the nonsingular finite matrix.
Equivalently $\beta_\lambda=I_\lambda(K_1,\dots,K_N)\pnt_0$,
where the polynomial is expressed in elementary symmetric generators.
One may calculate in the union first. Indeed $I_\lambda$ is a
combination of $P_\rho^0$ for $\rho\subseteq\lambda$ \cite[eq.~(18)]{RepO},
so the resulting point class has support in this rectangle by
\eqref{rp:mukai:two}. Contracting \eqref{rp:mukai:stagekernel} with $\beta_\rho$ gives
\[
 \langle\beta_\rho,f_\lambda\rangle
 =\delta_{\lambda\rho}\frac{h_\lambda}{G(V_0)},\qquad
 \U_N^{-1}f=\sum_{\lambda\subseteq(b^N)}
 \frac{G(V_0)}{h_\lambda}\langle\beta_\lambda,f\rangle\,\beta_\lambda .
\]
The pairing is coherent pushforward against a tautological class.
The compatible forward kernels do not assert that truncating an
arbitrary infinite inverse matrix commutes with enlarging the bounds.

\subsubsection{The Poincar\'e transform of the Laumon flags}\label{rp:mukai:fm}
Put $A=E^N$ and identify $\widehat A$ with $E^N$ in the convention
of \cite[eq.~(24)]{IntroAO}. Assume $[Q]$ has infinite order. For
$m\in\Z^N$ put $q_m=([Q^{m_i}])_i$ and let
$\cL_m=\cP|_{A\times\{q_m\}}$. Use the normalized covariant transform
\[
 \fm_{\cP}(F)=Rp_{A*}(\cP\otimes^{\mathbf L}p_{\widehat A}^*F).
\]
It sends the skyscraper $\kk_{q_m}$ to $\cL_m$ in degree zero.
The biextension property gives
$\cL_m\otimes\cL_n\simeq\cL_{m+n}$. This is the elementary point
case of Mukai duality \cite{RepMu}.

\paragraph{The support is determined before integration.}
For a based Laumon flag $E_i\subset E_{i+1}$ take
$\deg E_i=-d_i$ and $d_0=d_N=0$. Let
$A_i=t^{i-1}Q^{\mu_{N+1-i}}$ be the framing at infinity. Define
\begin{equation}\label{rp:mukai:Bflag}
 B_i=t^{1-i}\frac{\det(E_i|_0)}{\det(E_{i-1}|_0)},\qquad
 m_i=\mu_{N+1-i}+d_i-d_{i-1}.
\end{equation}
Here $\det E_0=1$. The determinant of $E_i$ on $\PP^1$ is the
line $\OO(-d_i[0])$ times its framing character $\prod_{a\le i}A_a$.
This holds in families since rigidification at infinity removes the
line from the base and the degree-zero Picard group of $\PP^1$ is
trivial. Its fiber at zero has the extra weight $Q^{d_i}$.
Consequently $B_i$ has character $Q^{m_i}$ on the entire degree
component. The elliptic Chern map of these lines selects $q_m$.
The exponents are exactly those of the monomial
\[
 \prod_i X_i^{\mu_{N+1-i}}\prod_{i<N}(X_i/X_{i+1})^{d_i}=X^m .
\]

\paragraph{The category used for the transform.}
Use the category of finite-length sheaves on $\widehat A$ supported
on the subgroup $\{q_m\}$ and the corresponding full triangulated
subcategory with such cohomology. Each object uses finitely many
points. Its Grothendieck group is free on the point simples by length
at each support. Give the image under Mukai's equivalence its own
Grothendieck group. Passing to the ambient Grothendieck group of
$A$ could identify different combinations of lines.
With scalar extension the two graded rings are
\[
 X^m\ \longleftrightarrow\ [\kk_{q_m}]
 \ \xrightarrow{\ \fm_{\cP}\ }\ [\cL_m] .
\]
The products are Laurent multiplication, convolution under addition,
and tensor product. Rigidity at the identity fixes the tensor
identifications. For formal $\omega$ one may use the Tate curve over
$\K((\omega))$ and take the lattice of series with finite grade
support at each order.

\subsubsection{Factorization of the Springer correspondence}
Let $\chi$ denote the assignment $X^m\mapsto[\kk_{q_m}]$ and
$\mathcal R=\fm_{\cP}\chi$. Use these maps coefficientwise on
Laurent polynomials completed in $\omega$. The inverse on their
image reads the graded multiplicities as Laurent coefficients.
For a source stage $Y=Y_{a,b}$ define the class with one tautological argument by
\begin{equation}\label{rp:mukai:master}
 \mathcal A_Y(W;X)=
 \frac{G(V_0)}{G(W)G(X)}
 \left(\frac{\det X}{\det V_0}\right)^{-a}
 \sum_{\lambda\subseteq((a+b)^N)}
 \frac{I_\lambda(Q^aW)I_\lambda(X)}{h_\lambda}.
\end{equation}
At $W=V_\mu$ it is precisely $\U_N\pnt_\mu$ by
\eqref{rp:mukai:binomial}. Its specialization $X=W_2$ agrees operationally
with \eqref{rp:mukai:stagekernel} on any target stage. This follows by the
same fixed-pair test as in Theorem~\ref{rp:mukai:stage}.

At order $\omega^l$ the exponents in $G(X)^{-1}$ are sums of
$r(e_i-e_j)$ with total cost $\sum r\le l$ by
\eqref{rp:miki:G}. Thus at order $\omega^l$ on $Y_{a,b}$ all grades
of $\mathcal A_Y$ satisfy $-a-l\le m_i\le b+l$. Indeed after restriction to any fixed row the weights of
$P_\mu^0$ have each coordinate in $[-a,b]$. Injectivity of operational
restriction gives the bound on the stage.
The same localization as in Theorem~\ref{rp:mukai:stage} applies.
The source of each pushforward is supported on a projective stage
times finitely many points at that order. Infinite order of $[Q]$
keeps these support labels distinct.

\begin{theorem}\label{rp:mukai:graded}
Write $\mathcal A_Y=\sum_m A_{Y,m}X^m$. The compatible correspondence
has the following graded Fourier-Mukai realization.
\[
 \sum_m A_{Y,m}\boxtimes[\kk_{q_m}]
 \quad\xrightarrow{\ 1\boxtimes\fm_{\cP}\ }\quad
 \sum_m A_{Y,m}\boxtimes[\cL_m] .
\]
On $v_\mu$ the image is
\begin{equation}\label{rp:mukai:globalu}
 \frac1{J_\mu}\,\mathcal R(G^{-1})
 \sum_{\mathbf d} c_{\mu,\mathbf d}\,[\cL_{m(\mu,\mathbf d)}],
\end{equation}
where $c_{\mu,\mathbf d}$ is the localized finite Laumon integral with
\eqref{rp:mukai:insert} and the degree factor $s^{-\sum_i d_i}$. The
normalized upper operations $K_r$ become tensor multiplication
by $\bigoplus_{|I|=r}\cL_{e_I}$, with $e_I=\sum_{i\in I} e_i$.
\end{theorem}
\begin{proof}
Apply the ordinary Fourier-Mukai functor to each point factor.
Contract the first factor against a coherent class on $Y$ as in
Theorem~\ref{rp:mukai:stage}. By Theorem~\ref{rp:sheaves:laumon}, the integral with
\eqref{rp:mukai:insert} gives $P_\mu^0(X)$ when summed with the weights
$X^m$ of \eqref{rp:mukai:Bflag}. The sum terminates by interlacing. This
proves \eqref{rp:mukai:globalu} by \eqref{rp:mukai:two}. Multiplication by $e_r(X)$
adds $e_I$ to the support label. Addition of points becomes tensor
product, proving the claim.
\end{proof}
The point-to-line operation is a genuine Fourier-Mukai functor.
The coefficients $A_{Y,m}$ are operational classes with localized
scalars. The whole displayed correspondence is a class, with its
normalization and support grading part of the construction.
A rational character need not be the character of an actual sheaf.

\subsubsection{Recovering the Springer kernel by holonomy}
The evaluation $X=V_\nu$ can be made on the Fourier-Mukai side.
Choose the flat structure with trivial connection on the multiplicative
cover and constant descent factors. In our convention a vector at $x$
is identified with $u^{-1}$ times that vector at $\omega x$ in
$\cL_u$. Parallel transport from $x$ to $\omega x$ and identification
back to the starting fiber therefore act by $u$. This flat structure
remembers the lift of $u$. It need not be unitary.

For two particles tensor the degree-$d$ line in Section~\ref{rep:doublekernel} with
$\cL_{t^{b+d}}$ on one auxiliary copy of $E$. The holonomy for one
period in the auxiliary factor and $\nu_1,\nu_2$ periods in the two
original factors is
\[
 t^{b+d}Q^{(b+d)\nu_1+(a-d)\nu_2}
 =(tQ^{\nu_1})^{b+d}(Q^{\nu_2})^{a-d}.
\]
The degree sum therefore gives the Macdonald numerator evaluated at
the second lattice. The extra factor just records the framing $V_0$.

\begin{proposition}\label{rp:mukai:hol}
For $N$ particles enhance each graded line on $A$ to the flat line
on $E\times A$ given by
\[
 \cL_{\,t^{\sum_i(N-i)m_i}}\boxtimes\cL_m .
\]
Write $\Hh_\nu$ for trace of its holonomy along the period vector
$(1,\nu_1,\ldots,\nu_N)$, extended linearly and coefficientwise.
Then
\[
 \Hh_\nu(\mathcal R f)=f(V_\nu),\qquad
 \Hh_\nu(\U_N^{\rm gr}\pnt_\mu)=K_{\mu\nu},
 \qquad \U_N^{\rm gr}=\mathcal R\U_N .
\]
The collection of these evaluations for dominant $\nu$ is faithful
on the Laurent module.
\end{proposition}
\begin{proof}
The trace on a single line is $t^{\sum_i(N-i)m_i}Q^{m\cdot\nu}$.
Tensor product multiplies traces for these lines. Apply this to
\eqref{rp:mukai:master}, including both boundary factors. For faithfulness
put $\nu_i=r_i+\cdots+r_N$ with $r_j\ge0$. With $Z_j=Q^{r_j}$ the
map $X_i=t^{N-i}\prod_{j\ge i}Z_j$ is a torus isomorphism.
The grid of nonnegative powers of $Q$ in the $Z_j$ is Zariski
dense since $Q$ is not a root of unity. Apply this argument at
each formal order.
\end{proof}
For formal $\omega$ these traces mean the inverse descent characters.
Analytic parallel transport is used only for the individual flat
lines. No convergence of the formal vacuum series is assumed.

\subsubsection{Global operators with the character grading}
For each degree write $[m]=[\cL_m]$. The assignments
\[
 \mathsf X_i[m]=[m+e_i],\qquad \mathsf T_i[m]=Q^{m_i}[m]
\]
satisfy $\mathsf T_i\mathsf X_j=Q^{\delta_{ij}}\mathsf X_j\mathsf T_i$.
The first is tensor product. The second uses the marked lift of $Q$,
or equivalently the inverse of the deck multiplier of $\cL_m$
in direction $i$. It does not require a meromorphic function on
$\widehat A$ interpolating $Q^{m_i}$ on the whole orbit.

There is also a realization by meromorphic sections on the compact
base. For fixed generic lifts take the frame
$b(x)=\tht(Qx)/\tht(x)$ of $\cL_Q$ on an elliptic factor.
Its multiplier is $Q^{-1}$. Write $b_m(x)=\prod_i b(x_i)^{m_i}$.
Use the subspace spanned grade by grade by these sections. Then
\begin{align*}
 (\mathsf X_i f_m)(x)&=b(x_i)f_m(x)
                  &&\text{in grade }m+e_i,\\
 (\mathsf T_i f_m)(x)&=Q^{m_i}\frac{b_m(x)}{b_m(Q_i x)} f_m(Q_i x)
                  &&\text{in grade }m.
\end{align*}
The ratio in the second line is elliptic. The translates commute
by telescoping, and the action on the marked span is exactly the
one above. A change of meromorphic frame conjugates these formulas.
For $N=2$ the first excited numerator is now the pair of sections
$b(x_1),b(x_2)$ in the two distinct lines of Section~\ref{rep:doublekernel}.

\paragraph{The full intertwining identity.}
On the symmetric Laurent module the root operators preserve
polynomials at every formal order. For example the apparent simple
poles of the two summands at $X_i=X_j$ cancel on symmetric inputs.
Perform this cancellation before taking the graded image.
Thus, with $\rho_3^{\rm gr}=\mathcal R\rho_3\mathcal R^{-1}$ on the
marked span and $\U_N^{\rm gr}=\mathcal R\U_N$, one has
\[
 \U_N^{\rm gr}\rho_2(a)
 =\rho_3^{\rm gr}(\Rot_\omega a)\U_N^{\rm gr}.
\]
This follows from the intertwining identity of Sections~\ref{rep:mirror} and~\ref{rep:hecke}. It is
an identity on a graded representation with the same generator
matrices. Tensoring by a fixed line alone does not implement it.

\paragraph{A scalar realization on a larger space.}
On $\prod_A(\cL_{e_i}^{\vee})^\times$, with tautological dual
vectors $v_i$, set $Z_i=v_i b(x_i)$. These are global meromorphic
functions. The substitutions $X_i=Z_i$ and $v_i\mapsto Qv_i$ give
the scalar quantum torus. One can instead lift $x_i\mapsto Qx_i$
by sending $v_i$ to $Qb(x_i)v_i/b(Qx_i)$. This gives the same action
on $Z_i$. Over a generic fiber $v_i=X_i/b(x_i)$ recovers the original
wave. This realization retains noncompact fiber variables.

\subsubsection{What globalizes over the parameter curves}
We now vary $(s,Q)$ on $E\times E$, with $t=sQ$. This is a
separate descent question from varying the particle coordinates.
Write $\cB=\cP(s,Q)$ for the Poincar\'e line with
multipliers $Q^{-1}$ and $s^{-1}$ in the respective variables.
For a vector $m$ put $k(m)=\sum_i\binom{m_i}{2}$.

\begin{proposition}\label{rp:mukai:line}
For the original finite Laumon genus, before \eqref{rp:mukai:insert}, the
coefficient of $X^m$ in $P_\mu^\omega$ is a meromorphic section of
\[
 \cB^{k(m)-k(\mu)} .
\]
For $N=2$ and $m=(b+d,a-d)$ this exponent is $d(d-a+b)$.
In particular the coefficient of $X_1X_2$ at $(2,0)$ is
$\tht(Q^2)\tht(t)/(\tht(Q)\tht(Qt))$, of exponent $-1$.
\end{proposition}
\begin{proof}
Let $D=\sum_{i<N}d_i$. At a fixed flag the $2D$ cotangent weights
have product
\begin{equation}\label{rp:mukai:det}
 \det T^*=Q^{D+\sum_{i<N}(d_i^2-d_i d_{i+1})}
           \prod_{i<N}(A_i/A_{i+1})^{d_i}.
\end{equation}
Here is a direct computation from \cite[Prop.~2.18(a)]{LaumonBF}.
At the flag let $d_{ia}$ be the individual degrees, summing to $d_i$,
and $d_{Na}=0$. The $i$th row contributes the signed strings
$(A_a/A_b)Q^j$ for $a\le i$, $b\le i+1$, $1\le j\le d_{ia}-d_{i+1,b}$,
minus the same-row strings for $b\le i$, $1\le j\le d_{ia}-d_{ib}$.
For negative endpoints interpret the sums by continuation from zero.
For $a\le i$, count the exponent of $A_a$ in row $i$.
The outgoing mixed strings contribute $(i+1)d_{ia}-d_{i+1}$ and the
incoming ones $-d_i+i d_{i+1,a}$. Subtract $2i d_{ia}-2d_i$ for
the same row. Include also $-d_i+i d_{i+1,i+1}$ for $a=i+1$.
Summation leaves $d_a-d_{a-1}$. For the $Q$ exponent sum
$j$ to $u$ as $(u^2+u)/2$. With $S_i=\sum_a d_{ia}^2$ the quadratic
part of row $i$ is
\[
 \tfrac12((1-i)S_i+iS_{i+1})+d_i^2-d_i d_{i+1}.
\]
The $S_i$ terms telescope and the linear part sums to $D$.
This proves \eqref{rp:mukai:det}.

Substitute \eqref{rp:mukai:Bflag} and $A_i=(sQ)^{i-1}Q^{\mu_{N+1-i}}$.
Since $|m|=|\mu|$,
\[
 \det T^*=s^{-D}Q^\kappa,\qquad
 \kappa=\tfrac12(\|m\|^2-\|\mu\|^2)=k(m)-k(\mu).
\]
For weights $w=s^\alpha Q^\beta$ this means
$\sum\alpha=-D$ and $\sum\beta=\kappa$.
In the fixed point term $s^{-D}\prod_w\tht(sw)/\tht(w)$, the
substitution $Q\mapsto\omega Q$ contributes $s^{-\kappa}$.
Under $s\mapsto\omega s$ each ratio contributes
$-\omega^{-\alpha}s^{-\alpha-1}w^{-1}$. The $2D$ signs cancel,
the power of $\omega$ cancels the prefactor, and the determinant
leaves $Q^{-\kappa}$. All flags in a given coefficient have these
same multipliers. This is exactly the Poincar\'e law.
\end{proof}

\paragraph{The resulting shifted product.}
On $A$ with parameters $(s,Q)$ the natural lines for these
unmodified degrees are
\[
 \mathscr M_m(x)=\cB^{k(m)}\otimes\bigotimes_i\cP(x_i,Q^{m_i}).
\]
A coefficient in Proposition~\ref{rp:mukai:line} carries the input
$\cB^{k(\mu)}$ into $\cB^{k(m)}$. The identity
$k(m+n)-k(m)-k(n)=m\cdot n$ and the biextension law give
\[
 \mathscr M_{m+n}(x)\simeq
 \mathscr M_n(x)\otimes\mathscr M_m(s^n x),
 \qquad s^n x=(s^{n_i}x_i)_i.
\]
Thus $f_n(x)f_m(s^n x)$ is a well-defined associative product of
graded meromorphic sections. The two bracketings give the same
three translates, with the same rigidification. This computes the
parameter twist directly from the finite Laumon tangent character.

\paragraph{Why the compensated kernel behaves differently.}
The insertion \eqref{rp:mukai:insert} recovers ordinary Macdonald
coefficients. It is a unit on the Tate chart. It is not an elliptic
change of trivialization over both parameter curves. Already for
$\mu=(2,0)$ the middle coefficient becomes
$(1+Q)(1-t)/(1-Qt)$. There is a stronger test using two rows and
two columns. For monic polynomials with rows $(4,0),(3,1)$ and
monomials $(3,1),(2,2)$ the cross ratio
$M_{11}M_{22}/(M_{12}M_{21})$ is
\[
 \frac{(1-t)(1-tQ^2)(1-Q^2)^2}
 {(1-Q)(1-Q^3)(1-tQ)^2}.
\]
This follows by taking $d=1,2$ and $d=0,1$ in Section~\ref{rep:doublekernel}.
It varies under $t\mapsto\omega t$, while the expression with
each $1-u$ replaced by $\tht(u)$ is elliptic. Diagonal changes of
source and target frames cancel in a cross ratio.

\subsubsection{What the unmodified kernel gives globally}
It is useful to separate a change of basis in the parameter variables
from the full Miki identity. Fix the partitions of a given size in a finite rectangle. Order them by dominance. Let $M_{\lambda\mu}$ denote
the coefficient of the monomial $X^\lambda$ in $P_\mu^\omega$, with
$\lambda$ dominant. It is also the coefficient of the corresponding
monomial symmetric polynomial, whose distinct monomials have
multiplicity one.

\begin{corollary}
The unmodified Laumon matrix defines a meromorphic unitriangular
automorphism of the bundle $\bigoplus_\mu\cB^{k(\mu)}$ on the
parameter surface. The inverses are compatible on downward closed
sets. This works as well after a common determinant translation.
\end{corollary}
\begin{proof}
The interlacing expansion in Section~\ref{rp:sheaves:integ} gives monicity and the usual
dominance bound. Indeed the interlacing chains correspond to
semistandard tableaux. Any $j$ letters occupy at most the total
size of the first $j$ rows since they appear at most $j$ times per
column. At the dominant extremal weight the unique tableau has
coefficient one. The reversed order in \eqref{rp:mukai:Bflag} does not change
the result by symmetry. Proposition~\ref{rp:mukai:line} puts $M_{\lambda\mu}$
in $\Hom(\cB^{k(\mu)},\cB^{k(\lambda)})$. The strict triangular
part is nilpotent on the rectangle. In the inverse, all intermediate
line powers cancel along every chain. Adding an integer to all parts
changes $k(\lambda)$ and $k(\mu)$ by the same amount.
\end{proof}

For two particles in degree two the block, with $(2,0)$ first, is
\[
 \begin{pmatrix}
 1&0\\[2pt] \tht(Q^2)\tht(t)/(\tht(Q)\tht(Qt))&1
 \end{pmatrix}
 \quad\text{on}\quad \cB\oplus\OO .
\]
The off-diagonal entry is a section of $\cB^{-1}$.
After the correction the entry would be $(1+Q)(1-t)/(1-Qt)$.
It fails the transformation law for $\cB^{-1}$. The cross ratio in the previous section
rules out repairing all the entries by separate line gauges.

This bundle statement concerns coefficients before attaching the
particle lines. On the compact particle torus a regular map between
two distinct degree-zero line bundles vanishes. Indeed a nonzero
section of their ratio would give an effective divisor numerically
equivalent to zero, which must be empty by intersection with an
ample class. Thus a triangular mixing of coefficients on the base
does not automatically lift to a morphism of the particle lines.

\subsubsection{Limits on a stronger Fourier-Mukai statement}
\paragraph{Finite rank on the compact particle torus.}
There is a stronger obstruction than the first excited wave.
Suppose all scalar transforms could be recovered from sections
of a single rank-$r$ bundle on $E^N$ by one common linear scalar
readout on the cover. Fix a generic lift $X$. Read the sections
at the $r+1$ lifts obtained by replacing $X_1$ by $\omega^jX_1$
for $0\le j\le r$. The resulting evaluation matrix must factor
through the same $r$-dimensional fiber. For the $r+1$ inputs
$\mu=(m,\ldots,m)$, $0\le m\le r$, the entries, after removing
common row and column factors, are
\[
 (\omega^{jm})_{0\le j,m\le r}.
\]
This Vandermonde matrix is invertible. Equivalently the contradiction
uses the ratios with the vacuum, so no analytic continuation of
$G$ is required.

Even at fixed determinant use $\mu=(m,0,\ldots,0,-m)$ and lifts
$(zX_1,X_2,\ldots,z^{-1}X_N)$ with $z=\omega^j$.
Macdonald triangularity gives distinct leading exponents $2m$ in
$z$, with nonzero coefficients at generic $X$. Indeed a strictly
dominated signature cannot attain both extremes $m,-m$.
Sampling on all the lifts detects any Laurent polynomial in $z$.
Thus the evaluation rank is unbounded in the relative sector too.

\paragraph{The parameter obstruction in every rank.}
For the Springer matrix on the vacuum and the first box, the
cross ratio after canceling all endpoint factors equals
\[
 \frac{1+t+\cdots+t^{N-2}+Qt^{N-1}}{1+t+\cdots+t^{N-1}} .
\]
This changes under $Q\mapsto\omega Q$ at fixed $t$. A Poincar\'e
line rescaling on either endpoint cannot give simultaneous parameter
descent of this normalized matrix.

\paragraph{The categorical boundary.}
A perfect equivariant complex on a finite-stage product restricts
at a pair of fixed points to a Laurent polynomial character.
Already at $\omega=0$ the preceding one-box entry has a pole at a
primitive $N$th root of $t$ for $N\ge2$ and generic $Q$.
Thus a single ordinary equivariant perfect kernel with the prescribed
restrictions cannot realize \eqref{rp:mukai:stagekernel}. Clearing scalar
denominators at a fixed order and stage changes the normalization.
There is also no equivalence on the first disconnected stage
implementing that matrix by an ordinary kernel. Its vacuum point
is indecomposable and its proposed output has nonzero restrictions
on several open and closed components. These tests leave room for
other categories or a different normalization.

The precise positive result is a compatible operational kernel on
the Springer fiber and its factorization through the support-graded
Poincar\'e transform at fixed lifts of $Q,t$. It does not assert
a global scalar transform on the compact particle torus.
\par\endgroup

%% file: sections/rep-limits.tex
\subsection{Descent of the kernel and the scalar rotation}\label{rep:limits}
\begingroup
\newcommand{\C}{\mathbb C}
\newcommand{\cP}{\mathcal P}
\newcommand{\cB}{\mathscr B}
\newcommand{\bc}{\widehat{\mathsf C}}
\newcommand{\bu}{\widehat{\mathsf U}}
\newcommand{\bb}{\widehat{\mathsf B}}
We can now compare two uses of the Poincar\'e line. In
Section~\ref{rep:mukai} each character gave a separate line.
In Sections~\ref{rep:strips} and~\ref{rep:reversal} a dynamical
shift compensated for the change of the line. We resume the notation
of Section~\ref{rep:exchange} and ask which parts of the formal
rotation can act on a single global module.

\subsubsection{Why one copy cannot carry this rotation}
We can test the need for two polarizations without fixing the
normalization of an intertwiner. Work over the fraction field of
the global Laurent algebra in $H_z$ over meromorphic functions of
$(Q,s,z)$. Indeed every lifted entry $aT^l$ appearing in these
matrices can be written $(a/h_z^l)H_z^l$ with a global scalar
$a/h_z^l$. One can take $H_z$ formal here. At generic parameters
its finite powers are independent on meromorphic sections by
interpolation on a finite subset of the $Q$-orbit.

\begin{proposition}
Identify the two finite-support modules by their dominant labels.
For $N\ge2$ there is no invertible linear map $F$ over this field
such that $F\bu_r(z)F^{-1}=\bb_r(z)$ for every $r$ and $F^4$ is
scalar.
\end{proposition}
\begin{proof}
The point module is the regular module for the commutative algebra
\[
 \mathbb F[\bu_1,\ldots,\bu_{N-1},\bu_N^{\pm1}]
\]
over the specified field $\mathbb F$. To see this, apply
$\bu_N^{\lambda_N}\prod_{r<N}\bu_r^{\lambda_r-\lambda_{r+1}}$
to the vacuum. The top signature is $\lambda$ and its coefficient
is nonzero. Each strip must add to its initial segment to attain
all the maximal partial sums. All remaining signatures are strictly
dominated by $\lambda$. Triangularity and finiteness below each
signature give a basis, proving the assertion.

Then $\bc^{-1}F$ commutes with multiplication and is a unit of
this Laurent algebra. Hence $F=c\,\bc\bu_N^l$, $c\in\mathbb F^\times$.
The fourth power shifts degree by $4Nl$, so $l=0$.
But $\bc$ on degree two has the nontrivial lower entry
$c_{2,1}T$ of Section~\ref{rep:bietrans}, also for larger $N$ by restriction to
two letters. Its fourth power has lower entry $4c_{2,1}T$.
\end{proof}

This obstruction fixes the indicated exchange and the identification
of the two bases. It allows the larger direct sum, other choices of
currents, and transforms on completions for which the vacuum is
no longer a free cyclic generator in this sense.

\subsubsection{The obstruction for the original scalar Miki action}
The formal automorphism of \cite[\S2.5]{RepKO} and the symmetric
dressing in Section~\ref{rep:mirror} use marked $Q,t$. We record two independent
tests of the stronger requirement that the same operators glue
by conjugation under the two periods.

\paragraph{The determinant relation.}
On symmetric Laurent functions let $M$ be multiplication by
$\prod_i x_i$ and $D=t^{\binom N2}\prod_i T_i$. The vacuum
dressing depends on ratios, so it does not change the latter.
The relation
\[
 DMD^{-1}M^{-1}=Q^N\,\mathrm{id}
\]
is invariant under simultaneous conjugation, including changes of
basis that mix weights. A period in $Q$ replaces its value by
$\omega^NQ^N$. Thus the named scalar generators cannot descend as
endomorphisms with that relation. This argument requires the
operators to act over the parameter base. A category in which the
generators also translate parameters changes the question.

\paragraph{A relative test retaining the marked edges.}
Even without the determinant direction, the original corrected
one-box weights on two consecutive rows have a useful invariant.
Up to endpoint factors the coefficients of the corrected moves
are $1$ and $R_0(V_2/V_1)$, where $R_0$ is $R$ with each
$\theta(u)$ replaced by $1-u$. Compare both paths from $(r,0)$
to $(r+1,1)$, $r\ge1$. Their ratio is
\[
 \frac{R_0(t^{-1}Q^{-r-1})}{R_0(t^{-1}Q^{-r})}.
\]
Endpoint rescalings cancel. This remains true of a gauge on a
dynamical line when both paths have the same total translation.
The ratio is rational and nonconstant in $t$, with a pole at
$t=Q^{-r-1}$ for generic $Q$. A rational function on $\C^\times$
with such a pole cannot have period $\omega$. The same square
uses the first two rows of $(r,0,\ldots,0)$ in any rank.

For the new strips the ratio instead uses $R$. All $b$ factors
and all common normalizations cancel. Both $R$ factors are in
the same line, so their ratio is elliptic. This is a local
explanation for why one must retain the spectral strip identity.
It also shows that the two kernels cannot differ merely by a
rescaling of marked endpoints.

\subsubsection{A finite obstruction to changing only the monomial frames}
Here is a stricter test than the example in Section~\ref{rep:bietrans}. Suppose two
independent commuting monomials $A,B$ realize the one-box operation
as $A+B$ and the determinant as a scalar multiple of $AB$.
Use the same symmetric frame $d_{ij}A^i B^j$ in every input wave
and retain the raw Laumon coefficients. Assume the usual monic
trigonometric normalization and formal deformations. We even
allow arbitrary scalar coefficients in a two-term Pieri rule.

The determinant shift of an entire row implies that
$d_{i+1,j+1}/d_{ij}$ depends only on $i+j$. Indeed the one-row
wave of length $i+j$ uses all those grades, and the raw
coefficients do not change on determinant translation.
With $r_n=d_{n-1,1}/d_{n,0}$ the monic one-row coefficients are
therefore
\[
 h(n,j)=c_{n,j}\prod_{l=0}^{\min(j,n-j)-1}r_{n-2l},
 \qquad r_n=1+\omega u_n+O(\omega^2).
\]
Comparing the first interior monomial fixes the second Pieri
coefficient. Each next monomial then requires
\begin{align*}
 0={}&h(n,j)+h(n,j-1)-h(n+1,j)\\
   &-(1+h(n,1)-h(n+1,1))h(n-1,j-1).
\end{align*}
The first variations for
$(n,j)=(3,2),(4,2),(5,2),(5,3),(6,2),(6,3),(7,2),(7,3)$
give eight equations on $u_2,\ldots,u_8$. For reproducibility,
put $Q=2,t=3$. Using
$\theta(v)=(1-v)(1-\omega(v+v^{-1}))+O(\omega^2)$, the
augmented matrix modulo $29$ is
\[
 \left(\begin{array}{rrrrrrr|r}
 8&20&16&0&0&0&0&23\\
 7&27&11&14&0&0&0&1\\
 0&27&5&9&15&0&0&24\\
 4&25&4&17&19&0&0&9\\
 0&0&15&20&20&6&0&23\\
 26&17&12&17&0&27&0&6\\
 0&0&0&14&12&6&17&2\\
 0&25&19&10&19&23&21&18
 \end{array}\right).
\]
Its determinant is $27$ modulo $29$. The augmented determinant
is therefore a nonzero rational function, proving inconsistency
at generic parameters. This test extends to any proposed rule
restricting to this two-letter face. The determinant quotients in
Theorem~\ref{rp:dynamical:global} act across monomial grades and evade this test.

\subsubsection{The geometric Fourier rotation}
There is a complementary categorical statement which makes clear
what the Poincar\'e line achieves. On $A=E^N$ write
$\cP(x,b)=\bigotimes_i\cP(x_i,b_i)$ and set
\[
 \mathsf W(a,b)F(x)=\cP(x,b)\otimes F(ax).
\]
Here $a,b$ are points of $A,\widehat A$, respectively, with
$E$ identified with its dual. These are translations and tensor
products in the Heisenberg groupoid of an Abelian scheme
\cite[\S3]{RepPol}. For the covariant Fourier-Mukai functor $\Phi$
with positive Poincar\'e kernel one obtains
\begin{align*}
 \mathsf W(a,b)\mathsf W(c,d)&\simeq
   \cP(a,d)\otimes\mathsf W(ac,bd),\\
 \Phi\mathsf W(a,b)&\simeq
   \cP(a,b)^{-1}\otimes\mathsf W(b,a^{-1})\Phi .
\end{align*}
The first identity is the biextension law. In the second, change
the integration variable from $x$ to $ax$ in the product
$\cP(x,y)\otimes\cP(x,b)$. The result is
$\cP(a,y)^{-1}\otimes\cP(a,b)^{-1}\otimes\cP(ax,yb)$.
This computation is relative over the parameter surface. Allowing
both $a$ and $b$ to use powers of $s,Q$ closes the operations under
rotation without moving the base. Conjugation has fourth power
one. The functor itself has the usual cohomological shift
$\Phi^2\simeq(-1)^*[-N]$ on a fixed Abelian variety \cite{RepMu}.

In particular the Laumon translations of Section~\ref{rep:mukai} are
\[
 W_m=\cB^{k(m)}\otimes\mathsf W(s^m,Q^m),\qquad W_m W_n\simeq W_{m+n}.
\]
Their transforms satisfy
\[
 \Phi W_m\simeq
 \cB^{-|m|}\otimes
 \bigl(\cB^{-k(m)}\otimes\mathsf W(Q^m,s^{-m})\bigr)\Phi .
\]
The excess line is common on each homogeneous block. On the
auxiliary elliptic curve the same functor takes $\cP(\xi,s)$ to
the point $s^{-1}$ with shift $[-1]$. Translation by $Q^j$ becomes
tensoring by $\cP(y,Q^{-j})$, whose fiber there is $\cB^j$.
This recovers exactly the line in \eqref{rp:dynamical:Pshift}. The numerical
matrices are maps on graded coefficient modules. No morphism
between distinct point sheaves is used to implement their mixing.
The categorical calculation alone does not identify the full
toroidal root currents under rotation.

\subsubsection{Comparison with existing constructions}
Yang and Zhao \cite[Lemma~5.1]{LaumonYZ} realize a change of a Poincar\'e
line by translation of a dynamical parameter in a sheafified
elliptic quantum group. Zhao and Zhong \cite{RepZZ} lift Fourier-Mukai
duality to categories for elliptic Hecke algebras. Rains
\cite[\S8]{RepR} studies a spherical Fourier transform in the
$C^\vee C_n$ setting. These results give relevant geometric
precedents. The computation here starts with the type $A$
omitted-column identity in Theorem~\ref{thm:dual-all-rank-pieri}. Its particular features are the
line \eqref{rp:dynamical:aLine}, the simultaneous descent of the two determinant
ratios, and the normalized strip reversal.
\par\endgroup

%% file: sections/rep-rotation.tex
\subsection{Charge conjugation and the obstruction to a meromorphic rotation}\label{rep:rigidity}
\begingroup
\newcommand{\C}{\mathbb C}
\newcommand{\PP}{\mathbb P}
\newcommand{\LL}{\mathscr L}
\newcommand{\rot}{\mathfrak F}
\newcommand{\bc}{\widehat{\mathsf C}}
\newcommand{\jj}{\mathfrak j}
\newcommand{\Alg}{\mathcal A}
\newcommand{\Dyn}{\mathcal D}
\newcommand{\Mom}{\mathcal M}
\newcommand{\Mer}{\operatorname{Mer}}
\newcommand{\ket}[1]{\lvert #1\rangle}
\newcommand{\sg}{\mathfrak q}
Consider the algebra of finite words of Section~\ref{rep:meromorphic},
with the two moment maps of Section~\ref{rp:toroidal:moments}.
The module exchange of Section~\ref{rep:exchange} suggests first
lifting its square. We shall see why taking a square root inside
this algebra is a stronger requirement.

\subsubsection{Charge conjugation in the algebra}\label{rp:toroidal:involution}
Fix $\tau\in E$ and a generic probe $z_0$. Write
\[
 \iota(u)=\frac{\tau}{Qu},\qquad z'=\frac1{t\tau z},
 \qquad D=\frac{b(z_0)b(z_0')}{s}
 =\frac{\theta(z_0t)\theta(z_0\tau)}
        {\theta(z_0Q)\theta(z_0s\tau)}.
\]
Thus $D$ is a meromorphic frame of $\LL(\tau/Q)^{-1}$,
which is the line needed to compensate
$\LL(\iota(u))=\LL(\tau/Q)\LL(u)^{-1}$.

\begin{theorem}\label{rp:toroidal:J}
The following formulas define an involution $J$ on $\Dyn$ and
$\Dyn^\times$, restricting to $\Alg$ and $\Alg^\times$.
\begin{align}
 J(E(f))&=F(D\, f\circ\iota),&
 J(F(h))&=E(D^{-1}h\circ\iota),\notag\\
 J(K(v))&=K(\iota(v)),&
 J(m_\pm(a))&=m_\mp(a).\label{rp:toroidal:JJ}
\end{align}
Cartan jets transform by Taylor expansion. In particular
$J(K_v^{[j]})=(-1)^j K_{\iota(v)}^{[j]}$.
\end{theorem}
\begin{proof}
Inverting the edge ratios interchanges the two shuffle kernels.
Equation \eqref{rp:toroidal:cartan} follows from $g(1/u)=g(u)^{-1}$.
The sign change of $du/u$ under $\iota$ compensates the reversal
of the commutator in \eqref{rp:toroidal:res}. Interchanging the two moments
conjugates $\sigma$ to $\sigma^{-1}$. Applying the map twice
fixes every generator. Finally theta inversion gives
\[
 J(E(p_z))=\frac{b(z_0)b(z_0')}{b(z)b(z')}\,F(p_{z'}^{-1}).
\]
\end{proof}

\paragraph{Specialization.}
For $\tau=t^{N-1}$ put $\bar\mu=(-\mu_N,\ldots,-\mu_1)$ and
\[
 \jj\ket\mu=\left(\frac{T}{D\ell^{N-1}}\right)^{-|\mu|}
              \ket{\bar\mu}.
\]
In two particles $z'=1/(zt^2)$. In every rank
$V_{N+1-i}(\bar\mu)=\tau/V_i(\mu)$ at the ordered anchors.
Reversing the rows in \eqref{rp:toroidal:action} exchanges the two ordered
products, and the power of $T$ in $\jj E(f)\jj$ becomes
$\mu_i-1$ with coefficient $D\ell^{N-1}/\lambda_{N+1-i}
=D\lambda_i$. Also $k(\bar\mu)=k(\mu)+|\mu|$, so $\jj$
exchanges the moments. This realizes $J$ on the particle module.

\subsubsection{Can the involution be a square?}\label{rp:toroidal:no}
\begin{theorem}\label{rp:toroidal:rigid}
Every $\C$-algebra automorphism of $\Dyn$ or $\Dyn^\times$
preserves the charge grading up to one overall sign. Its square
preserves charge. In particular no such automorphism has square $J$.
\end{theorem}
\begin{proof}
First recover the moment algebra intrinsically. A unit has a single
shift in every large rank, since the convex hull of its support
plus that of its inverse is the point zero. By
Corollary~\ref{rp:toroidal:support} it lies in the diagonal algebra, as does
its inverse. This is a polynomial algebra over $\Mom$ in the
Cartan jets, with possible inverses of the zeroth jets. A unit
there is a unit of $\Mom$ times a Laurent monomial in the inverted
evaluations. If $u$ and $1+u$ are both units, the Laurent monomial
is constant. Conversely each copy of the field $\Mer(E)$ is
generated over $\C$ by elements with this property. Hence
\[
 \Mom=\C\bigl[u:\ u,\ 1+u\ \text{are units}\bigr]
\]
inside either algebra. Every automorphism preserves $\Mom$.

Let $\phi$ be an automorphism and $\beta=\phi|_{\Mom}$.
For nonzero $E(f)$ apply $\phi$ to \eqref{rp:toroidal:moment}. Every nonzero
charge-$j$ component of $\phi(E(f))$ forces
\[
 \beta\sigma\beta^{-1}=\sigma^j
\]
by cancellation in the domain. The infinite order of $\sigma$
makes $j$ unique, independently of $f$. The same argument for
$\phi^{-1}$ gives an integer $l$ with $jl=1$. For a word of
charge $n$ the identical calculation gives charge $jn$. Since
$J$ reverses charge, it cannot be a square.
\end{proof}

\paragraph{The surviving order-four operation.}
On the direct product of two copies the map
\[
 (a,b)\longmapsto(Jb,a)
\]
has square $(Ja,Jb)$. Acting on the point and polynomial modules
separately it is implemented by
\[
 \rot(v,w)=(\jj\,\bc^{-1}w,\bc v),\qquad
 \rot^2=\operatorname{diag}(\jj,\bc\jj\bc^{-1}),\qquad
 \rot^4=1 .
\]
This follows immediately by conjugating the two block actions.
The operation exchanges the two central idempotents. Dropping
the idempotents and restricting to the diagonal copy fails since
$(Ja,a)$ is generally outside the diagonal. Theorem~\ref{rp:toroidal:rigid}
rules out every other square root on the single copy as well.

\subsubsection{Removing the moment maps}\label{rp:toroidal:bare}
Does the obstruction come entirely from the choice of moments?
The Cartan evaluations already distinguish the two orientations.

\begin{lemma}\label{rp:toroidal:normal}
In $\Alg$ the nonzero normal elements, up to scalars, form the
free commutative monoid on $K(v)$, $v\in E$. In $\Alg^\times$
the units modulo scalars form the free Abelian group on the same
generators. The centralizer of all $K(v)$ in either algebra is
its Cartan subalgebra, with the indicated inverses if present.
\end{lemma}
\begin{proof}
Normal means $x\Alg=\Alg x$. For $x\ne0$ normal write
$xK(v)=B x$. In every large rank the convex hull of the shift
support of $B$ is zero by addition of convex hulls. Hence $B$
is Cartan. On any nonzero shift $n$ of $x$, writing $Y$ for
the outgoing particle coordinates gives
\[
 B(Y)=\prod_i r(vQ^{n_i}/Y_i).
\]
Distinct shifts give distinct meromorphic functions, since $r$
has no nontrivial $Q$-period and no nonzero power of $Q$ preserves
its divisor. Thus $x$ is Cartan by Corollary~\ref{rp:toroidal:support}.
The same argument with $B=K(v)$ proves the centralizer statement.
The unit assertion in the localization follows from the proof of
Theorem~\ref{rp:toroidal:rigid} with constant coefficients.

Write $x=P(K)$ for a polynomial in finitely many jets. For
$f\ne0$ normality gives $P E(f)=B_f P$. The right factor $P$
has no shifts, so $B_f$ is supported on single upper moves.
The disjoint-row argument in Theorem~\ref{rp:toroidal:main} forces
$B_f=\sum_i E(f_i)P_i(K)$. Evaluate at a move with edge label
$u$. After canceling the common row weight we get
\[
 f(u)P\bigl(K(\cdot)g(\cdot/u)\bigr)
     =P(K)\sum_i f_i(u)P_i(K).
\]
This is a polynomial identity in jets by Lemma~\ref{rp:toroidal:jets}. The
jet change on the left is invertible linear at generic $u$.
Consequently the two polynomials $P(K g)$ and $P(K)$ have the
same degree and are proportional. Products of the multiplying
jets are dense in all invertible jets by Lemma~\ref{rp:toroidal:jets} with
$B=g$. The line through $P$ is therefore invariant under that group.

The subgroup with constant jet one at every point is unipotent.
It acts trivially on the invariant line and transitively on jets
with fixed nonzero constant terms. Hence $P$ depends only on
the zeroth jets. The remaining independent scalings force it to be
a monomial. Conversely \eqref{rp:toroidal:cartan} in both directions shows
that each $K(v)$ is normal. Freeness follows from Theorem~\ref{rp:toroidal:main}.
\end{proof}

\begin{theorem}\label{rp:toroidal:barethm}
Every $\C$-algebra automorphism of $\Alg$ or $\Alg^\times$
preserves the charge grading up to an overall sign. Neither
algebra admits a square root of $J$.
\end{theorem}
\begin{proof}
For each $v$ the equation
$K(v)X=\alpha_v(X)K(v)$ defines an automorphism by normality
and cancellation. The $\alpha_v$ commute. By Lemma~\ref{rp:toroidal:normal}
an automorphism of the algebra acts on this family by a permutation
in the polynomial case, or by an invertible integral monomial
change in the localized case. Each monomial has finite support,
including those of the inverse change. The Cartan subalgebra is
characteristic by the centralizer assertion.

For $X\ne0$ take the ideal of Laurent polynomials in finitely
many commuting variables $Z_v$ such that $P(\alpha)X=0$, allowing
all finite sets of indices. This ideal and its quotient ring are
transported by the above monomial changes. For $E(f)\ne0$ the
ideal is precisely the ideal of relations among the functions
\[
                   Z_v=g(v/u),\qquad u\in E.
\]
Indeed a Laurent polynomial in the adjoint operators multiplies
the test $f(u)$ by the corresponding function, and the one-letter
action is injective. For $F(h)\ne0$ use $Z_v=g(v/u)^{-1}$.
The two ideals are prime, of transcendence degree one in the
sense that their quotient fields have that degree. Both exclude
the identity character $Z_v=1$. To see this, take two probes
whose finite inverse images of $1$ are disjoint. The image of
$E$ in $(\PP^1)^2$ is closed, so a polynomial relation on the
torus separates the point $(1,1)$ from that image.

The two ideals are distinct. Otherwise, for each finite set of
probes the closures of the two images in the product of projective
lines agree. For fixed $u$ one could then find $u'$ matching
those finitely many values. Compactness gives one $u'$ working
for every probe, including values zero and infinity.

This would make a translate of $g$ equal to $1/g$. Its divisor
has zero triple $\sg^{-1}$ and pole triple $\sg$. Each triple
has product one, so such a translation would have order dividing
three. It would also lie in the torsion-free group
$\langle Q,t\rangle$. The identity does not exchange these triples.

Now let $X$ be the image of a nonzero $E(f)$ or $F(h)$. Its
transported ideal has the same transcendence degree and still
excludes the identity. At a maximal disjoint shift with $p+q$
moved rows it must vanish on
\[
 Z_v=\prod_{i=1}^p g(v/u_i)
           \prod_{j=1}^q g(v/w_j)^{-1},
\]
with independent generic edge labels. This follows by applying
the adjoint actions to the nonzero coefficient at this shift.
If $p+q\ge2$, two distinct probes have algebraically independent
values by the Jacobian argument of Lemma~\ref{rp:toroidal:jets} applied to
two edge labels. The signs only reverse Jacobian columns.
That contradicts transcendence degree one. A purely diagonal
component is impossible since it tests the identity character.
Thus only single upper or lower terms with Cartan coefficients
can occur.

For either orientation that occurs, the ideal of $X$ is contained
in the corresponding one-letter ideal. In fact containment must
be equality. A proper further prime quotient of this domain of
transcendence degree one over $\C$ cannot retain a nonconstant
transcendental element. Indeed, lift such an element and take
the minimal polynomial of a nonzero element of the additional
prime over the rational field in that lift. Clearing denominators
and reducing gives a nonzero polynomial in the transcendental
element from the constant term. This is impossible.
The two distinct one-letter ideals are therefore permuted.
All upper generators go to the same orientation and all lower
generators to its opposite. The Cartan stays in degree zero.
This proves the assertion.
\end{proof}

\paragraph{Scope of the obstruction.}
The argument concerns the exact algebraic square \eqref{rp:toroidal:JJ}.
It also excludes a square that differs from $J$ by a
charge-preserving automorphism. It uses no assumption that an
automorphism is continuous in a spectral parameter or preserves
the individual probes. It does use the finite support of each
word in each particle module and the availability of all ranks.
\par\endgroup

%% file: sections/rep-framing.tex
\subsection{A toroidal rotation with an additional spectral framing}\label{rep:framing}
\begingroup
\newcommand{\Z}{\mathbb Z}
\newcommand{\U}{\mathcal U}
\newcommand{\Rot}{\mathcal S}
\newcommand{\F}{\mathcal F}
\newcommand{\Mom}{\mathcal M}
\newcommand{\ket}[1]{\lvert #1\rangle}
On a formal chart the mode number supplies the second integer
grading. Giving it its own moment maps allows the two directions
to rotate together. We construct this extension and compare the
resulting action with the original determinant translates.

\subsubsection{A rotation after restoring the second grading}\label{rp:toroidal:formal}
We can recover an order-four algebra automorphism on a different,
formal object. The mode number supplies the grading direction
lost on passing to meromorphic test sections. We first match its
square, including the scalar on a single box.

\paragraph{From a spectral test to modes.}
Fix multiplicative lifts. Conjugate a matrix by the diagonal
operator $T^{k(\mu)}$ to remove its auxiliary translations. For
$\phi(x,s)=\theta(sx)/(\theta(x)\theta(s))$ one has
\begin{equation}\label{rp:toroidal:kronecker}
 -\theta'(1)\phi(x,s)
     =\sum_{n\in\Z}\frac{x^n}{1-s\omega^n},
 \qquad |\omega|<|x|<1.
\end{equation}
Indeed compare the Laurent integrals on the circles of radii $r_0$
and $|\omega|r_0$ in this range for $r_0$. The crossed pole
is at $\omega$, with residue $s^{-1}/\theta'(1)$ for
$\phi(x,s)\,dx/x$. The multiplier of $\phi$ is $s^{-1}$.
Take the test $\phi(u/\alpha,s)$ or $\phi(u/\beta,s^{-1})$.
After dividing out the explicit Fourier coefficients and the
factor $\ell^{1-N}$ for the upper edge, \eqref{rp:toroidal:action} gives
\begin{align}
 y_n^+\ket\mu
 &=\sum_i V_i^n\prod_{j<i}R(V_i/V_j)\ket{\mu+e_i},\notag\\
 y_n^-\ket\mu
 &=\sum_i (V_i/Q)^n\prod_{j>i}R(V_j/V_i)\ket{\mu-e_i},\label{rp:toroidal:modes}\\
 p_m\ket\mu&=\sum_i V_i^m\ket\mu,\qquad m\ne0.\notag
\end{align}
In this section $p_m$ denotes the Cartan power sum. The spectral
probe notation of \eqref{rp:toroidal:factors} will no longer be used. These are the normalized
level-$(0,0)$ modes of \cite[Appendix C]{RepKO} in the conventions
of Section~\ref{rep:mirror}. The powers are extracted one edge at a time. There
is no common convergence annulus for all signatures. In particular
$u^n$ for $n\ne0$ is not a meromorphic function on $E$.

Put $L=D\ell^{N-1}$, $\tau=t^{N-1}$. After the diagonal conjugation
the particle involution becomes $\ket\mu\mapsto L^{|\mu|}\ket{\bar\mu}$.
Thus the desired square on these modes is
\begin{equation}\label{rp:toroidal:square}
 p_m\longmapsto\tau^m p_{-m},\qquad
 y_n^\pm\longmapsto L^{\pm1}(\tau/Q)^n y_{-n}^{\mp}.
\end{equation}
This follows directly by reversing the rows in \eqref{rp:toroidal:modes}.

\paragraph{The formal algebra.}
Use the completed elliptic toroidal algebra of \cite{RepKO}
over formal $\omega$, with the surviving elliptic parameter
identified on the two boundaries. Give $p_m$ bidegree $(0,m)$
and $y_n^\pm$ bidegree $(\pm1,n)$. Use the rotation
$\Rot_\omega=\F^{-1}\Rot_0\F$ of Section~\ref{rep:mirror}, obtained from
\cite[\S2.5]{RepKO} with the symmetric dressing recalled below.
The dressing preserves bidegrees. The trigonometric orientation is
\[
 p_1\longmapsto \ell^-_0\longmapsto p_{-1}
 \longmapsto\ell^+_0\longmapsto p_1 .
\]
Here $\ell_n^\pm$ are normalized trigonometric root modes.
The center has degree $(0,0)$. The four modes and the center
generate before completion, so the rotation acts on degrees by
$(d,m)\mapsto(-m,d)$.

\begin{lemma}\label{rp:toroidal:formalJ}
At level $(0,0)$ the symmetrically dressed rotation satisfies
\[
 \Rot_\omega^2(p_m)=p_{-m},\qquad
 \Rot_\omega^2(y_n^\pm)=Q^{-n}y_{-n}^{\mp}.
\]
\end{lemma}
\begin{proof}
For $\Rot_0^2$ the two Cartan modes $p_{\pm1}$ and the root
modes of index zero follow from the cycle. Apply the square to
$[p_{\pm1},\ell_n^\epsilon]=
\epsilon(Q^{\pm1}-1)\ell_{n\pm1}^\epsilon$ for
$\epsilon=\pm1$. Induction gives the stated trigonometric root
formula for every index. At level zero in both centers the mixed
bracket is a constant times the difference of the positive and
negative Cartan series at total mode index. Hence the positive
coefficient of index $m>0$ goes to $Q^{-m}$ times the negative
one of index $-m$, and conversely with the inverse factor.
Taking the logarithms with
$c_m=(1-t^{-m})(1-s^m)/m$, $c_{-m}=-Q^m c_m$ gives
$p_m\mapsto p_{-m}$.

For clarity, let $a$ be the current argument, with currents
expanded as $\sum_n y_n^\pm a^{-n}$. At this level the dressing
fixes $p_m$ and takes $y^+(a)$ to $B(a)\ell^+(a)$,
$y^-(a)$ to $\ell^-(a)B(a)$, where Section~\ref{rep:mirror} gives
\[
 B(a)=\exp\left[-\frac12\sum_{j>0}
 \frac{\omega^j(t^j+(Q/t)^j-1-Q^j)}{j(1-\omega^j)}
 (a^jp_{-j}+Q^{-j}a^{-j}p_j-1-Q^{-j})\right].
\]

Under $\Rot_0^2$ the factor becomes $B(1/(Qa))$.
It commutes with either root at its own argument, since the
two contributions to the commutator of its logarithm have sum
$(Q^{-j}-1)+Q^{-j}(Q^j-1)=0$. The formula follows by undoing
the dressing.
\end{proof}

\paragraph{Dynamical extension.}
Use two independent copies $\Mom_1,\Mom_2$ of the moment algebra.
The first records charge and the second records mode number.
On the formal chart one can use separate rational functions of
the four multiplicative arguments over the scalar field, then
complete in $\omega$. This allows the Laurent expansions of
elliptic functions on a chosen chart. In particular a shift by
$Q^{\pm1}$ is continuous coefficientwise. For a homogeneous
element $X_{d,m}$ impose
\begin{equation}\label{rp:toroidal:extended}
 X_{d,m}A=\sigma_1^d\sigma_2^m(A)X_{d,m},
 \qquad A\in\Mom_1\otimes\Mom_2 ,
\end{equation}
where the maps are those of Section~\ref{rp:toroidal:moments}. This defines
an associative crossed product by additivity of bidegrees, first
on homogeneous finite sums and then in the formal completion.
Let $\epsilon$ exchange the two arguments of one moment pair.

\begin{theorem}\label{rp:toroidal:positive}
Take two central scalar units $x,y$, fixed by the rotation.
An order-four automorphism of the formal crossed product is given by
\begin{align}
 \widetilde{\Rot}(X_{d,m})&=x^d y^m\Rot_\omega(X_{d,m}),\notag\\
 \widetilde{\Rot}(A_1\otimes A_2)&=\epsilon(A_2)\otimes A_1 .
 \label{rp:toroidal:rotation}
\end{align}
Its square exchanges the two arguments in each moment pair.
At level $(0,0)$ it induces \eqref{rp:toroidal:square} when $xy=L$ and
$y/x=\tau$. In rank two take $L=D\ell$ and $\tau=t$.
The same prescription works for arbitrary $N$.
\end{theorem}
\begin{proof}
The substitution on moments conjugates
$\sigma_1^d\sigma_2^m$ to $\sigma_1^{-m}\sigma_2^d$.
This proves compatibility with \eqref{rp:toroidal:extended}. The square
contributes $(xy)^d(y/x)^m$ in front of $\Rot_\omega^2$.
Apply Lemma~\ref{rp:toroidal:formalJ}. The four bidegrees sum to zero, so
the scalar product around the full orbit is one. The fourth power
on the moments is also one.
\end{proof}

\subsubsection{What is global and what still needs a lift}
For the formal extension $x,y$ can be free parameters, independent
of particle number. The specialization $x^2=L/\tau$, $y=\tau x$
requires a square root on the chosen chart. On a particle module
keep the first pair at $\xi Q^{\pm |\mu|}$ in the conjugated frame and
tensor with functions of the second pair. A mode of index $m$
acts on this added factor by $\sigma_2^m$. This gives
\eqref{rp:toroidal:extended} by direct multiplication. Forgetting the second
moment multiplications and restricting to functions constant in
that pair recovers the old modal action. This restriction is
not preserved by the quarter turn. Its square preserves the two
copies individually and agrees with the prescribed reflection.

There are three precise limits to the result.
\begin{enumerate}
\item The first moment pair comes from the determinant translates
of Section~\ref{rp:toroidal:moments}. The second requires a grading
independent of the original signature. In
Section~\ref{rep:framing-sheaves} we realize it by retaining the
scalar automorphisms of the framing.
\item The Fourier expansion \eqref{rp:toroidal:kronecker} chooses a lift and
a chamber. A meromorphic current is generally a sum over infinitely
many mode numbers. The quarter turn sends these to infinitely
many charges. Neither finite-word algebra is closed under that
operation. Even on a fixed module an infinite sum over charges
requires a space of sections with specified support or convergence.
\item The calculation gives an associative algebra automorphism.
The coproduct of Section~\ref{rep:coproduct} uses total charge.
Section~\ref{rep:co-rotation} compares its mode expansions under
rotation with a common pair of moments for each degree.
Gluing these expansions under independent period changes of
$Q$ and $t$ is a further question.
A completion in which the first moment algebra remains characteristic
and the charge components remain separated would retain the
obstruction of Theorem~\ref{rp:toroidal:rigid} whenever the same cancellation
argument applies.
\end{enumerate}

\paragraph{Relation to earlier work.}
The toroidal factors are familiar. In particular the theta ratio
in the sheaf calculation of \cite[(5.45)]{RepN} uses the two weights
$t,Q/t$ here. The formal elliptic rotation is due to Konno and
Oshima \cite[\S2.5]{RepKO}. Their moment maps in \S2.6 involve the
central change of the elliptic parameter. The two moments of Section~\ref{rp:toroidal:moments} act on the coefficient line of the Laumon
matrix. The additional claims here concern the finite meromorphic
presentation, its rigidity and the normalization \eqref{rp:toroidal:square}
of the formal extension. A single global Miki transform on the
original dynamical sheaf does not follow from the formal result.

\subsubsection{Why the second moments need another variable}\label{rp:toroidal:extra}
A common framing supplies the second grading on the lift. First
we show why changing basis within the original signature space
cannot achieve this.

\begin{proposition}\label{rp:toroidal:blocked}
Keep the original two moment maps and the lifted diagonal Cartan
modes \eqref{rp:toroidal:modes} on integral signatures. Assume generic lifts
with $p_1(\mu)\ne0$ for all signatures. There is no commuting
second moment pair acting by matrices on these same coefficient
spaces and obeying \eqref{rp:toroidal:extended}. It suffices to require one
of the new moment fields. Matrix entries may mix signatures and
need not act by multiplication on the auxiliary curve.
\end{proposition}
\begin{proof}
Work with coefficient spaces of meromorphic sections, so that
a nonzero meromorphic scalar function acts invertibly. We require
that projections to all signatures separate outputs and that
matrix elements of multiplication by the diagonal operators be
defined. Let $B(f)$ be the new moment attached to a field element
$f$ and let $B(f)_{\nu\mu}$ be one entry. The element
\[
       m_+(a)-m_-\bigl(a(Q^{2|\mu|}\cdot)\bigr)
\]
annihilates the column at $\mu$ and acts invertibly at $\nu$
of different total degree for a suitable $a$. Commuting this
element past $B(f)$ forces $|\nu|=|\mu|$ for any nonzero entry.

Put $p_m(\lambda)=\sum_i V_i(\lambda)^m$. If $\delta$ denotes
the shift on the new field, the Cartan relation gives
\[
 p_m(\nu) B(f)_{\nu\mu}
          =p_m(\mu) B(\delta^m f)_{\nu\mu}.
\]
Applying the equation for $m=1$ repeatedly and comparing gives,
for a nonzero entry and $c=p_1(\nu)/p_1(\mu)$,
\[
 p_m(\nu)=c^m p_m(\mu),\qquad 1\le m\le N .
\]
In rank two the sum and the product of the two spectral points
now determine them up to this common factor and permutation.
Equal degree gives $c^2=1$, and $-1$ is excluded since $c$ is
a ratio of two spectral points in the torsion-free group.

In all ranks Newton's identities give the multiset equality
$\{V_i(\nu)\}=\{cV_i(\mu)\}$. Equal degree gives $c^N=1$.
Again $c\in\langle Q,t\rangle$, so $c=1$, and the distinct
$t$ powers imply $\nu=\mu$. Equivalently, before fixing degree,
the finite set of $t$ exponents forces $c$ to be a power of $Q$,
corresponding to the same determinant translate on every row.

We have proved $B(\delta f-f)_{\nu\mu}=0$ for all entries.
Choose $f$ with $\delta f-f\ne0$. Its difference is a unit in
the new field, and hence must act invertibly. This contradiction
also applies to a completion with the stated matrix properties
that retains the original signature vectors.
\end{proof}

\paragraph{A free common spectral framing.}
Adjoin a multiplicative variable $a$ and use the loop module with
vectors $\ket{\mu,j}=\ket\mu\, a^j$, $j\in\Z$. Keep an independent
auxiliary argument $\eta$ for meromorphic coefficients. In the
conjugated frame the two pairs act at
\[
 (\xi Q^{|\mu|},\xi Q^{-|\mu|}),\qquad
 (\eta Q^j,\eta Q^{-j}).
\]
Let any mode $X_{d,m}$ act by its original matrix times $a^m$.
For \eqref{rp:toroidal:modes} this is precisely the substitution $V_i\mapsto
aV_i$ on every row. All pair ratios are unchanged. The outgoing
labels have total degree $|\mu|+d$ and framing exponent $j+m$.
The two shifts in \eqref{rp:toroidal:extended} follow immediately.
In two particles the Cartan eigenvalue on the Laurent variable
becomes multiplication by $a^m(X^m+Y^m)$. It is no longer a
scalar on each original coefficient space.

The involution is now
\[
 \ket{\mu,j}\longmapsto L^{|\mu|}\ket{\bar\mu,-j}.
\]
It gives the square in \eqref{rp:toroidal:square} on the extended modes and
exchanges both pairs of moment arguments. The same calculation
works on every finite sum of signatures and framing monomials.
The framing integer is independent of total degree. Identifying
it with a determinant translate inside the original module would
reintroduce Proposition~\ref{rp:toroidal:blocked}.

\paragraph{The two-particle picture.}
Take $\mu=(a_1,a_2)$ and framing exponent $j$. The bidegree
is $(a_1+a_2,j)$. A quarter turn should put $-j$ on a new loop
variable in the ordinary eRS module and leave $a_1+a_2$ as its
polynomial degree. For example the mode $p_1$ increases $j$ by
one on the input and decreases the new loop exponent by one on
the output. The zero mode of the upper root leaves $j$ unchanged
and increases the polynomial degree by one. This determines where
to put the two moments on the ordinary eRS side.

\subsubsection{A formal intertwiner for the two extended modules}\label{rp:toroidal:framed}
Write $\rho_2,\rho_3$ for the two formal level-$(0,0)$ actions in
Section~\ref{rep:mirror}. In the second, $p_m$ multiplies by $\sum X_i^m$,
and the root modes are elliptic Ruijsenaars shifts with degree
equal to the mode index. Thus $\rho_3(X_{d,m})$ changes ordinary
polynomial degree by $m$. We use the degree-preserving intertwiner
from Section~\ref{rep:mirror}
\[
 \U_N P_\mu^\omega=\frac{P_\mu^0(X)}{J_\mu G(X)},\qquad
 \U_N\rho_2(X_{d,m})=
 \rho_3(\Rot_\omega X_{d,m})\U_N .
\]
Here $P_\mu^0$ is the monic Macdonald polynomial, $J_\mu$ the
diagonal change of the ordered pair factors and $G$ the degree-zero
Ruijsenaars gauge. With $R_0=R|_{\omega=0}$ these are
\begin{align*}
 J_\mu&=\prod_{i<k}\prod_{l=1}^{\mu_i-\mu_k}
 \left[\frac{R_0(t^{i-k}Q^{-l})}{R(t^{i-k}Q^{-l})}\right]^{1/2},\\
 \log G(X)&=\sum_{m>0}
 \frac{\omega^m(1-t^m)(1+(Q/t)^m)}
 {2m(1-\omega^m)(Q^m-1)}\sum_{i\ne k}(X_i/X_k)^m .
\end{align*}
The square roots in $J_\mu$ have constant term one.
This is the dressed intertwiner. The unmodified
finite Laumon matrix of Section~\ref{rp:toroidal:particles} has a different role.

In the target module let $b_0$ be a loop variable. A mode
of bidegree $(d,m)$ acts there by $b_0^d\rho_3(X_{d,m})$.
On $b_0^k$ times a Laurent polynomial of degree $l$ take the
moment pairs at
\[
 (\eta Q^k,\eta Q^{-k}),\qquad (\xi Q^l,\xi Q^{-l}).
\]
Use the incoming frame of Section~\ref{rp:toroidal:extra} for the source.
\begin{proposition}\label{rep:framedmap}
In every rank the following formal map intertwines the extended
actions through $\widetilde{\Rot}$ of \eqref{rp:toroidal:rotation}.
\[
 \widetilde{\U}_N(P_\mu^\omega a^j)
 =x^{|\mu|}y^j b_0^{-j}\frac{P_\mu^0(X)}{J_\mu G(X)} .
\]
\end{proposition}
\begin{proof}
The input degree pair $(|\mu|,j)$ goes to $(-j,|\mu|)$, as
required by the moment exchange in \eqref{rp:toroidal:rotation}. Applying
$X_{d,m}$ before the map contributes the extra scalar $x^d y^m$
and the loop factor $b_0^{-m}$. These are precisely the character
and the first degree of the rotated mode. The remaining identity
is the intertwining property of $\U_N$.
\end{proof}
\paragraph{The return map.}
For independent units $x,y$ use the involution
\begin{equation}\label{rep:framedreturn}
 J_{x,y}\ket{\mu,j}
   =(xy)^{|\mu|}\left(\frac{y}{x\tau}\right)^j
      \ket{\bar\mu,-j}.
\end{equation}
Row reversal contributes $\tau^m$ times the unframed square of
Lemma~\ref{rp:toroidal:formalJ} on a mode of degree $(d,m)$.
The coefficient in \eqref{rep:framedreturn} changes by
$(xy)^d(y/(x\tau))^m$ along this move. Their product gives
$(xy)^d(y/x)^m$, as required by Theorem~\ref{rp:toroidal:positive}.
Both moment pairs are reversed. For $xy=L$ and $y/x=\tau$ this
recovers the involution of Section~\ref{rp:toroidal:extra}.
Since $J_{x,y}^2=1$, using $J_{x,y}\widetilde{\U}_N^{-1}$ on
the return leg gives an order-four map on the direct sum.
\par\endgroup

%% file: sections/rep-framing-sheaves.tex
\subsection{The two gradings on the moduli stack of sheaves}
\label{rep:framing-sheaves}
\begingroup
\newcommand{\Z}{\mathbb Z}
\newcommand{\C}{\mathbb C}
\newcommand{\OO}{\mathcal O}
\newcommand{\Y}{\mathcal Y}
\newcommand{\U}{\mathcal U}
\newcommand{\D}{\mathsf D}
\newcommand{\GG}{\mathbb G_m}
\newcommand{\PP}{\mathbb P}
\newcommand{\TT}{\mathbb T}
\newcommand{\pnt}{\epsilon}
\newcommand{\rot}{\widetilde{\mathcal S}}
\newcommand{\ket}[1]{\lvert #1\rangle}

The charge counts modifications of the sheaf. What does the mode
number count? Recall that a fractional ideal comes with a trivialization
on the punctured disk. Multiplying this trivialization by a scalar
fixes the ideal as a submodule and acts with weight one on its vectors.
Retaining this scalar symmetry gives the missing grading. The two
integers that rotate are the index of the lattice and the weight
of the scalar action on a class. The distinction matters even for
the Cartan modes, which preserve every lattice.

\subsubsection{The double line}
Write $w$ for the nilpotent coordinate of Section~\ref{rep:sheaves}
to distinguish it from the scalar $y$ in the rotation.
Take $R_2=\C[[z]][w]/(w^2)$ with weights $Q^{-1},t$ on $z,w$.
Allow the trivialization away from zero to take values in a line $A$
on the base of the family. At a fixed point the lattice and its
quotient by $z$ are
\[
 M_{r,s}=\C[[z]]z^{-r}w\oplus\C[[z]]z^{-s},\qquad
 W_A=(M_{r,s}/zM_{r,s})\otimes A,\qquad r\ge s .
\]
Write $a=[A]$ for the scalar character. The roots of $W_A$ are
$aV_1=atQ^r$ and $aV_2=aQ^s$. The point class
$v_{r,s}a^j$ has degrees $(r+s,j)$, with the normalization
of \eqref{rp:sheaves:g} taken before tensoring by $A$.
A choice of a line in $W_A$ gives the same relative tangent and
the same equation of $w$-invariance as in Section~\ref{rep:sheaves}.
The insertion of the $m$th power of the chosen line, however, has
weight $m$. Consequently, with $R=R_\omega$,
\begin{align*}
 y^+_m(v_{r,s}a^j)
   &=a^{j+m}\bigl(V_1^m v_{r+1,s}
      +V_2^m R(V_2/V_1)v_{r,s+1}\bigr),\\
 y^-_m(v_{r,s}a^j)
   &=a^{j+m}\bigl((V_1/Q)^mR(V_2/V_1)v_{r-1,s}
                       +(V_2/Q)^m v_{r,s-1}\bigr),\\
 p_m(v_{r,s}a^j)&=a^{j+m}(V_1^m+V_2^m)v_{r,s}\qquad(m\ne0).
\end{align*}
At $r=s$ the inadmissible terms vanish by $R(1/t)=0$.
In particular, at the trivial lattice $p_1$ gives
$(1+t)a v_{0,0}$ and $y^+_0$ gives $v_{1,0}$. These two moves
separate the gradings at the very first step.

Let $B$ be the target framing line and let $X_1,X_2$ be the
roots of $W_B$. In the normalization of
Proposition~\ref{rep:framedmap}, the kernel below gives
\[
\begin{array}{c c c c}
 \text{input}&\text{target index}&\text{value on that component}
       &\text{scalar weight}\\[6pt]
 v_{1,0}&0&\displaystyle\frac{x(X_1+X_2)}{J_{1,0}G(X)}&1\\[12pt]
 a v_{0,0}&-1&\displaystyle\frac{y}{G(X)}&0
\end{array}
\]
Both images vanish off the indicated component. Thus adding a box
becomes raising the scalar weight, while raising the scalar weight
becomes lowering the index.

\subsubsection{Scalar changes of framing in arbitrary rank}
Keep the finite bounds of Section~\ref{rp:sheaves:setup} and put
$R_N=\C[[z]][w]/(w^N)$. An object over a test scheme consists of
a line $A$ and a family of lattices in $R_N[z^{-1}]\otimes A$.
Isomorphisms are induced by isomorphisms of the line. We have
retained only the scalar changes of the given punctured
trivialization. Tensoring the lattice by $A^{-1}$ gives an ordinary
fractional ideal $M$. Thus the moduli stack and its universal
quotient are
\begin{equation}\label{rep:scalarstack}
 \mathfrak Y=[\Y/\GG]\simeq\Y\times B\GG,\qquad
 W_A=W\otimes A,\qquad W=M/zM .
\end{equation}
Here $B\GG$ classifies lines. Equivalently, on each projective
scheme $Y_{r,s}$ use $\TT\times\GG$-equivariant coherent $K$-theory.
The last torus acts trivially on the scheme and by scalars on the
universal lattice. We localize the original torus $\TT$ as in
Section~\ref{rep:sheaves} and keep the Laurent character ring of
the last torus. Decomposition into weights is exact
\cite[Theorem~4.7]{RepBS}. We complete in $\omega$ with finite
weight support at each order.

On $z^rR_N\subset M\subset z^{-s}R_N$ put
\[
 c(M)=\operatorname{rk}(M/z^rR_N)-Nr,\qquad W_0=R_N/zR_N.
\]
This index is independent of the bound. On the lattice
$M_\mu=\bigoplus_i\C[[z]]z^{-\mu_i}w^{N-i}$ it equals $|\mu|$.
Two operations read the two degrees. The first is multiplication
by the relative determinant
\begin{equation}\label{rep:frame-det}
 \frac{\det W_A}{A^N\det W_0}=Q^{c(M)}.
\end{equation}
In fact $M/z^{r+1}R_N$ has successive quotients $M/z^rR_N$ and
$Q^{-r}W_0$ in one filtration, and $W$ and $Q^{-1}(M/z^rR_N)$
in the other. Taking determinants gives \eqref{rep:frame-det}.
The second operation is equivariant pullback under $A\mapsto A\otimes Q$,
where $Q$ denotes the one-dimensional torus representation.
It takes $a^j$ to $Q^j a^j$. In particular the second degree
is available even on the component $c=0$.

\begin{theorem}\label{rep:framed-actions}
In every rank the Hecke correspondences of
Theorem~\ref{rp:sheaves:modules} on \eqref{rep:scalarstack} realize
both modules of Proposition~\ref{rep:framedmap} for the extended
algebra of Theorem~\ref{rp:toroidal:positive}. The point class
$v_\mu a^j$ has bidegree $(|\mu|,j)$. For a homogeneous symmetric
Laurent polynomial $f_l$ of degree $l$, the tautological realization is
\begin{equation}\label{rep:component-target}
 b_0^k f_l(X)\ \longmapsto\
 \begin{cases}
 f_l(W_B),&c(M)=k,\\
 0,&c(M)\ne k
 \end{cases}
 \qquad\text{in bidegree }(k,l).
\end{equation}
\end{theorem}
\begin{proof}
On the point side $\pnt_\mu$ is the point pushforward on $\Y$
tensored with the trivial character on $B\GG$, and
$v_\mu=\pnt_\mu/g_\mu^\omega$. Both projections of a Hecke
correspondence keep the same line $A$. The relative tangent
$\operatorname{Hom}(U,W/U)$ and the Koszul equation have scalar
weight zero. The upper and lower insertions are $(S\otimes A)^m$
and $(S\otimes A/Q)^m$, respectively. The Cartan power sum of
$W_A$ has weight $m$ as well. Hence a homogeneous element
$X_{d,m}$ changes the two degrees by $(d,m)$ and its matrix
is $a^m\rho_2(X_{d,m})$.

On the function side extend the tautological class by zero from
the open and closed component of index $k$.
The upper correspondence pulls back from the
modified lattice of index $c+1$. Thus $y^-_m$ takes input supported
at $k$ to output supported at $k-1$. The lower correspondence
$y^+_m$ takes $k$ to $k+1$. In each case the insertion increases
the scalar weight by $m$. The Cartan preserves the support.
This is exactly $b_0^d\rho_3(X_{d,m})$ in \eqref{rep:component-target}.

To see injectivity take compatible restrictions over all finite
bounds. The character of $B$ separates the homogeneous degrees.
For fixed $k$ the tuples $V_\mu$ with $|\mu|=k$ are dense in
\[
 \prod_i X_i=t^{\binom N2}Q^k .
\]
Indeed, to any such signature add nonnegative multiples of the
vectors with $i$ initial entries $N-i$ and $N-i$ remaining entries
$-i$, for $1\le i<N$. These preserve dominance and span a sublattice
of finite index in the sum-zero lattice. The corresponding monomial
map is an isogeny onto the product-one torus, and the nonnegative
powers of $Q$ are dense in the multiplicative group. A homogeneous
polynomial vanishing on the displayed fiber vanishes everywhere by
common dilation over an algebraic closure. This argument also works
for Laurent polynomials and extends coefficientwise.

Finally, on a bidegree $(n,j)$ evaluate the moment pairs at
\[
 (\xi Q^n,\xi Q^{-n}),\qquad(\eta Q^j,\eta Q^{-j})
\]
on the source and interchange $\xi,\eta$ on the target.
These are functions of the two operations following
\eqref{rep:scalarstack}, with independent auxiliary arguments.
Evaluating a moment before a move of degree $(d,m)$ uses the
outgoing degrees decreased by $(d,m)$. This gives exactly
\eqref{rp:toroidal:extended}, first for separate rational functions
and then in the formal completion.
\end{proof}

\paragraph{The normalized KS current.}
On the scalar extension the current in Theorem~\ref{rp:edim:th:cartan}
acts by rescaling the spectral argument,
\[
 \mathcal H(u)(v_\mu a^j)=v_\mu a^j
 \frac{\prod_i\theta(uaV_i)}
      {[u^0]\prod_i\theta(uV_i)} .
\]
Multiplying $u$ by $a$ leaves the constant coefficient unchanged.
The mode $H_r$ therefore preserves the index and takes $j$ to
$j+r$. Its rotation takes the target component $k$ to $k-r$.
In particular $H_N$ contributes the character $a^N$ of
$\det W_A$, whereas the relative determinant in
\eqref{rep:frame-det} has weight zero.

\subsubsection{The determinant and the Picard stack of the projective line}
There is a single line bundle that records both operations. Glue the
lattice to its given frame off zero on the multiple curve
\[
 \pi:\PP^1\times\operatorname{Spec}(\C[w]/(w^N))\longrightarrow\PP^1.
\]
Write $\mathcal I$ for the rank-one torsion-free sheaf with
scalar framing $A$ and
$\mathcal O_{\rm mult}$ for the structure sheaf of this curve.
At finite bounds take the preimage of $M/z^r R_N$ under the
quotient of $\mathcal O_{\rm mult}(s[0])$ by
$\mathcal O_{\rm mult}(-r[0])$. Tensor this preimage by $A$ to
obtain $\mathcal I$. The pushforward $\pi_*\mathcal I$ is a vector
bundle of rank $N$ and degree $c(M)$ on each fiber. Indeed it is
flat over the base by the finite construction and is torsion-free
on the smooth reduced curve on each fiber. Define
\begin{equation}\label{rep:framepic}
 \mathcal I\longmapsto
 \det(\pi_*\mathcal I)\otimes\det(\pi_*\mathcal O_{\rm mult})^{-1}
       \otimes A^{1-N}
 \simeq \OO(c(M)[0])\otimes A .
\end{equation}
The power $1-N$ reduces the scalar weight of the determinant
from $N$ to one. The isomorphism follows from the degree and
the identification of the fiber at infinity with $A$, since a
degree-zero line on $\PP^1$ rigidified at infinity is trivial
also in families. The ratio of the fibers at zero and infinity
is precisely \eqref{rep:frame-det}.

Thus the degrees in Theorem~\ref{rep:framed-actions} are the component
and the character of the stabilizer on the Picard stack
$\operatorname{Bun}_1(\PP^1)\simeq\Z\times B\GG$.
The duality between $\Z$ and $B\GG$ is the elementary case of
Cartier duality for group stacks \cite[Example~A.5]{RepAr}.
For two points $(n,A)$ and $(k,B)$ the normalized pairing line is
\begin{equation}\label{rep:gradepair}
 \mathcal P\big((n,A),(k,B)\big)=A^k\otimes B^n .
\end{equation}
For example, in the determinant of cohomology formula of
\cite[Theorem~8.1.2]{RepCH}, use $\OO(n[0])\otimes A$ and
$\OO(k[0])\otimes B$ and divide by the same pairing with $A,B$
trivial. The exponent of $A$ is
$\chi(\OO(n+k))-\chi(\OO(n))=k$, and that of $B$ is $n$.
This normalization removes the equivariant factor from the two
copies of the marked divisor.

On the Picard stack alone take coherent sheaves with finite
component support. Tensor the input of weight $j$ on component
$n$ by \eqref{rep:gradepair} and take invariants in the source
scalar group. This is the exact projection
\begin{equation}\label{rep:project-weight}
 \big(A^j\otimes A^k\otimes B^n\big)^{\mathbb G_{m,A}}
 =
 \begin{cases}
 B^n,& k=-j,\\
 0,& k\ne-j .
 \end{cases}
\end{equation}
The transform exchanges a component and a character with a sign.
Its square is inversion, and its fourth power is the identity.
This calculation explains the sign of the loop exponent in
Proposition~\ref{rep:framedmap}.

\subsubsection{The kernel on the two sheaf modules}
\begin{theorem}\label{rep:framed-kernel}
On two finite Springer stages let $\mathcal K$ be the class
\eqref{rp:mukai:stagekernel} evaluated on the two \emph{untwisted}
quotients $W_1,W_2$. On the components of indices $n,k$ with scalar
lines $A,B$, respectively, take
\begin{equation}\label{rep:frameproduct}
 \widetilde{\mathcal K}
   =x^n y^{-k}\,(A^k\otimes B^n)\,\mathcal K(W_1,W_2).
\end{equation}
With the auxiliary parameters exchanged as in
Proposition~\ref{rep:framedmap}, the compatible kernels induce
$\widetilde{\U}_N$ from the point module to the tautological
module for every $N$. They intertwine the level-$(0,0)$ actions
through the rotation of Theorem~\ref{rp:toroidal:positive}.
\end{theorem}
\begin{proof}
The scalars $x,y$ are coefficient units. The line factor is the
pullback of \eqref{rep:gradepair} along \eqref{rep:framepic} on
the two factors. The pairing with the source is proper integration
on its projective lattice stage followed by the exact projection
\eqref{rep:project-weight}. These are separate operations.
For $v_\mu a^j$ with $n=|\mu|$, Theorem~\ref{rp:mukai:stage}
gives the restriction to component $k$ of the target as
\[
 \left.\widetilde{\U}_N(v_\mu a^j)\right|_k
 =
 \begin{cases}
 \displaystyle x^n y^j
      \frac{P_\mu^0(W_2\otimes B)}{J_\mu G(W_2\otimes B)},
              & k=-j,\\[6pt]
 0,           & k\ne-j .
 \end{cases}
\]
Indeed $P_\mu^0$ is homogeneous of degree $n$ and $G$ has degree
zero. The factor $B^n$ therefore tensors all the roots of $W_2$
by the same line. The point normalization supplies $J_\mu^{-1}$
as in \eqref{rp:mukai:two}. This is exactly the image of the
formula of Proposition~\ref{rep:framedmap} under
\eqref{rep:component-target}. A mode of degree $(d,m)$ on the
source now changes the two output degrees by $(-m,d)$, and the
change of scalar is $x^d y^m$.

Both the index and the line are preserved under enlargement of
the bounds. Thus the formula is compatible with point pushforward
and target restriction. Take the union on the point side and
the compatible tautological classes on the target side, with
finite component and character support at each order. The map
is invertible there by Theorem~\ref{rp:miki:inter} on the homogeneous
pieces and \eqref{rep:project-weight}. There is no requirement that
one fixed target stage see every source character.
\end{proof}

\paragraph{The square as duality of lattices.}
Use the $\C[[z]]$-valued pairing on $R_N$ given by the coefficient
of $w^{N-1}$ in a product. It pairs opposite basis vectors with
value one, with equivariant target of weight $\tau=t^{N-1}$.
Define
\[
 M^\#=\{u\in R_N[z^{-1}]\mid [w^{N-1}](uM)\subset\C[[z]]\},
 \qquad (M,A)\longmapsto(M^\#,A^\vee).
\]
Multiplication by $w$ is self-adjoint, so $M^\#$ is a fractional
ideal. At finite bounds this is the annihilator for the perfect
pairing given by $[z^{-1}w^{N-1}]$ between
$z^{-s}R_N/z^rR_N$ and $z^{-r}R_N/z^sR_N$. Stability under $z$
tests all the negative coefficients. Thus the map works in families,
interchanges the bounds and squares to the identity. It gives
\[
 M_\mu^\#=M_{\bar\mu},\qquad
 W_{A^\vee}(M^\#)=\tau W_A(M)^\vee .
\]
For $N=2$ this takes $(r,s,j)$ to $(-s,-r,-j)$.

On point pushforwards the involution takes
$\pnt_\mu a^j$ to $\pnt_{\bar\mu}a^{-j}$. On $v_\mu a^j$
it has the extra factor
$g_{\bar\mu}^\omega/g_\mu^\omega=\tau^{|\mu|}$, since the
pair factors in \eqref{rp:sheaves:g} are permuted. Consequently
multiplying its action on incoming degree $(n,j)$ by
\[
 (xy/\tau)^n\bigl(y/(x\tau)\bigr)^j
\]
gives precisely \eqref{rep:framedreturn}. On the tautological
side pullback takes $f_l(X)$ on component $k$ to
$\tau^l f_l(X^{-1})$ on component $-k$. Its corresponding
normalization on incoming degree $(k,l)$ is
$(xy\tau)^k\bigl(y/(x\tau)\bigr)^l$.
Indeed $J_{\bar\mu}=J_\mu$, $G(X^{-1})=G(X)$ and
$P_\mu^0(X^{-1})=P_{\bar\mu}^0(X)$ by triangularity and
invariance of the Macdonald pairing under inversion.
Substituting into the preceding theorem shows that the two
normalized involutions are conjugate under $\widetilde{\U}_N$.

\paragraph{A second marked point.}
One can also realize the integer $j$ as a modification of a sheaf
on the same multiple curve. Frame it away from zero and infinity,
keep $M$ at zero and prescribe at infinity the scalar lattice
$u^{-j}\C[[u]][w]/(w^N)$ with $u=1/z$.
We take the discrete, reduced scalar locus at infinity
\cite[Example~1.3.12(i)]{RepZhu}. The resulting space is
$\coprod_{j\in\Z}\Y$. The degree of the rank-$N$ pushforward is
$c(M)+Nj$, so the two local indices are independent.
On the direct sum over $j$, tensoring by $\OO(m[\infty])$ with
its frame off infinity sends $j$ to $j+m$ and leaves the lattice
at zero unchanged. Under the identification of the weight-$j$
summand with the copy indexed by $j$, this realizes the factor
$a^m$ in a point mode. The same identification on the target
sends the weight-$l$ part to the copy indexed by $l$.
In these terms the component of the kernel from $(n,j)$ to
$(k,l)$ is
\[
 \begin{cases}
 x^n y^j\,\mathcal K(W_1,W_2), & k=-j,\quad l=n,\\
 0,                           & \text{otherwise}.
 \end{cases}
\]
The scalar modification at infinity changes the total degree by
$N$ for a unit step, whereas a box at zero changes it by one.
The frame on the complement remembers their locations separately.

The construction uses the scalar symmetry of the framing or,
equivalently at the level of the graded modules, an additional
modification at infinity. Forgetting that datum returns the
obstruction of Proposition~\ref{rp:toroidal:blocked}. The Picard
factor \eqref{rep:gradepair} is independent of both $Q$ and $t$
and has a Fourier transform on sheaves. For the full Springer
kernel the assertion is in localized equivariant $K$-theory on
the formal chart. Gluing the rotated currents over both elliptic
parameter curves remains open.
\par\endgroup

%% file: sections/rep-miki-coproduct.tex
\subsection{Rotation of the coproduct}\label{rep:co-rotation}
\begingroup
\newcommand{\Rot}{\mathcal S}
\newcommand{\F}{\mathcal F}
\newcommand{\JJ}{\mathscr J}
\newcommand{\Ad}{\operatorname{Ad}}
\newcommand{\op}{\mathrm{op}}
\newcommand{\dm}{\Delta_{\rm mer}}
\newcommand{\Tw}{\mathscr T}
\newcommand{\trho}{\rho^{\rm t}}
The ordering in~\eqref{rep:co-formula} distinguishes the two ends
of every pair. Reversing this order is part of the half-turn.
For a quarter-turn one must also change which two generators
are primitive. We make both assertions precise. The half-turn
acts on the meromorphic algebra itself. For the quarter-turn we
use the completed modes and give the corresponding particle
calculation on a multiplicative cover.

\subsubsection{Reversing the two lists}
\begin{proposition}\label{rep:co-half}
For the same $\tau,D$ in the two factors,
\begin{equation}\label{rep:co-j}
              \dm J=(J\otimes J)\dm^{\op}.
\end{equation}
The right side exchanges the blocks and acts once on the common
moments. In the two-row algebra of Section~\ref{rep:coproduct}
no invertible element conjugates the coproduct to its opposite.
\end{proposition}
\begin{proof}
Reflect the incoming divisor by $x\mapsto\tau/x$ and each
edge argument by $\iota(u)=\tau/(Qu)$. The identity
$r(x/(Qu))=r(u/x)$ matches every spectator factor.
Reversing the lists then interchanges the two formulas for
the roots. This proves~\eqref{rep:co-j}, including the jets by
Taylor expansion. Within a block the same calculation reverses
the rows. On the common moments the involution reverses the
charge and interchanges the two arguments.

An intertwiner must commute with the product of the two Cartans.
The separating property~\eqref{rep:fixed-div} forces each shift
to preserve $[u]+[v]$. At independent anchors this leaves only
the zero shift. With the moments suppressed, an invertible
intertwiner from $\dm$ to $\dm^{\op}$ would therefore be
multiplication by a meromorphic function
$P(u,v)$ satisfying
\[
 \frac{P(Qu,v)}{P(u,v)}=r(u/v),\qquad
 \frac{P(u,Qv)}{P(u,v)}=r(v/u)^{-1}.
\]
For fixed generic $v$, the divisor of the first quotient has
total multiplicity zero on every $Q$-orbit. On the orbit of $v$
the right side has two poles and no zeros. With moments the
numerator in the first ratio becomes $P(Qu,v;Qy_+,Q^{-1}y_-)$.
Sum the orders on the prime divisors $u=Q^k v$ in $E^4$.
The left side again telescopes and the right side has sum $-2$.
\end{proof}

There is a useful distinction between a function of the present
positions and a matrix on a labeled orbit. Define
\[
 \phi_0(x)=1,\qquad \phi_{n+1}(x)=r(Q^n x)\phi_n(x)
                      \quad(n\in\mathbb Z).
\]
On generic anchored lists with positions $V_i=a_i Q^{\mu_i}$ put
\begin{equation}\label{rep:co-label}
 P_{AB}(\mu)=\prod_{i\in A,\ j\in B}
                  \phi_{\mu_i-\mu_j}(a_i/a_j).
\end{equation}
Increasing $\mu_i$ or $\mu_j$ gives exactly the two ratios
above. The inverse steps verify the lower edges. Thus $P_{AB}$
intertwines the two orders. Pairwise factorization proves
compatibility with every further split, and
$\phi_{-n}(1/x)=\phi_n(x)^{-1}$ gives $P_{BA}=P_{AB}^{-1}$.
Changing the origin of a row changes the normalization, since
$\phi_{n-k}(Q^kx)=\phi_n(x)/\phi_k(x)$.

This calculation also checks the elliptic normalization.
Let $j$ be the character of~\eqref{rp:correction:J}. With
$\ell_\omega$ as in~\eqref{rp:toroidal:factors} one obtains
\[
 \frac{\phi_n^\omega(x)}{\phi_n^0(x)}
 =\left(\frac{\ell_0}{\ell_\omega}\right)^n
     \left(\frac{j(x)}{j(Q^n x)}\right)^2.
\]
Indeed $j(x)/j(Qx)=C(x)$ and
$C(x)^2=R_\omega(x)/R_0(x)$. The square reflects the change
from one order to its opposite.

\subsubsection{Which coproduct rotates?}\label{rep:co-orders}
Remove the auxiliary translations and pass to the normalized
modes~\eqref{rp:toroidal:modes} at level $(0,0)$. In the frames
$\lambda_i=\ell^{N-i}$ the upper current acquires the overall
factor $\ell^{1-N}$ before normalization. On splitting off a
right block of size $n$ the frames on the left are multiplied by
$\ell^n$. This cancels the factor $\ell^{-n}$ in the lower
spectator Cartan. The upper normalization cancels the analogous
factor on the other block. Thus the pair factor of the modes is
$R_\omega$, while the meromorphic tests use $r=R_\omega/\ell$.

Write $\Delta_\omega^{\op}$ in the convention of
Proposition~\ref{rp:correction:coprod}. Its two Cartan series on
a row are the expansions of $R_\omega(w/V)$ at the two ends,
coefficientwise in $\omega$. Indeed the logarithm of $R_0(x)$
at zero is $\sum_{m>0}Q^m c_m x^m$, and the other expansion uses
$R_0(x)=R_0(1/(Qx))$. The elliptic correction is $k(w)^2$
from Section~\ref{rep:correction}. With the root delta function
evaluated at the lower endpoint, the two terms of each Drinfeld
coproduct recover exactly the two terms of~\eqref{rep:co-formula}
in these frames. This comparison is made on edges by expansion
and rational continuation at each formal order. It gives no
common Laurent annulus for all signatures.

For any automorphism $S$ write
\[
                 \Delta^S=(S\otimes S)\Delta S^{-1}.
\]
In the rest of this subsection put $\Delta=\Delta_\omega^{\op}$
and $\Delta_0=\Delta_{\mathrm{KO},0}^{\op}$.
In particular $\Delta^{\op}$ now denotes the flip of $\Delta$.
Already at $\omega=0$ one has
$\Rot_0(p_1)=\ell^-_0$. The former is primitive and the latter
lowers two rows with coefficients $R_0(v/u),1$. A diagonal
conjugation of the two bare shifts leaves them commuting.
The weighted shifts have the two different path coefficients
$R_0(v/u)$ and $R_0(v/(Qu))$. Thus a purely Cartan twist
cannot implement the quarter-turn. A twist starting with the
identity in $\omega$ cannot do so either.

\subsubsection{The trigonometric factor}\label{rep:co-trig}
Bourgine distinguishes rotating the coproduct from conjugating
it by a two-tensor \cite[\S2.3]{RepB}. We use the intertwining
identity of Feigin, Jimbo, Miwa and Mukhin
\cite[Lemma~A.5]{RepFJMMFinite} and verify the cocycle condition
in the completion needed here.

We give the dictionary since the direction of the quarter-turn
matters. Specialize both centers of \cite{RepFJMMFinite} to one,
omit the degree operators, and take
$(q_1,q_2,q_3)=(Q^{-1},t,Q/t)$. In their notation use
\begin{equation}\label{rep:co-dict}
 e_n\mapsto\frac{\ell^-_n}{Q-1},\qquad
 f_n\mapsto\frac{Q\ell^+_n}{Q-1},\qquad
 h_r\mapsto\frac{p_r}{r(Q^r-1)}\quad(r\ne0).
\end{equation}
For $r>0$ the coefficient denoted by $\kappa_r$ in
\cite{RepFJMMFinite} is
\[
 (1-Q^{-r})(1-t^r)(1-(Q/t)^r)=r(Q^r-1)c_r .
\]
This differs in sign from our $\kappa_r$ in Section~\ref{rep:mirror}.
Under~\eqref{rep:co-dict} the logarithmic coefficients of
$\psi^\pm$ therefore become $c_r p_r$ and $-c_{-r}p_{-r}$.
The Cartan brackets are $-e_{n+r}/r$ and $f_{n+r}/r$.
The mixed bracket $[\ell^-_i,\ell^+_j]$ has coefficient
$(Q-1)/(Qc_1)$ in front of the Cartan difference.
The quadratic factors exchange their orientations on inverting
the parameter triple and interchanging the two roots, and the
Serre relations are homogeneous. This gives precisely
$\Delta_0$ from \cite[(2.5)--(2.8)]{RepFJMMFinite}.
Their principal and homogeneous degrees are $(-d,m)$ in our
notation. Their $\theta$ acts as $\Rot_0$ preceded by the
character $Q^{-d}$, as one checks on the four generators of
\eqref{rp:miki:cycle}. Such characters leave the coproduct
unchanged under transport. Hence their perpendicular coproduct
is $\Delta_0^{\Rot_0^{-1}}$.

Let $\mathcal R_-$ denote exactly the factor
\cite[(5.5)]{RepFJMMFinite}, in~\eqref{rep:co-dict}. Define
\begin{equation}\label{rep:co-Tzero}
           \Tw_0=(\Rot_0^{-1}\otimes\Rot_0^{-1})\mathcal R_- .
\end{equation}
Its nonconstant terms have first degree $(d,m)$ with $d\ge0$,
$m<0$, and the opposite degree on the right. We complete in this
cone. Each bidegree has a finite tensor coefficient.

\begin{lemma}\label{rep:co-cocycle}
The tensor $\Tw_0$ is counital and satisfies
\begin{align}
 \Delta_0^{\Rot_0}&=\Ad_{\Tw_0}\Delta_0,
          \label{rep:co-conj}\\
 \Tw_{0,12}(\Delta_0\otimes1)\Tw_0
       &=\Tw_{0,23}(1\otimes\Delta_0)\Tw_0.
          \label{rep:co-coc}
\end{align}
Here and below $\Ad_U(A)=UAU^{-1}$.
\end{lemma}
\begin{proof}
The square of $\Rot_0$ sends the coproduct to its opposite.
This follows on the four generators from
Lemma~\ref{rp:toroidal:formalJ}, since
$\psi^-(w)$ goes to $\psi^+(1/(Qw))$ and conversely.
The second equality in \cite[Lemma~A.5]{RepFJMMFinite} is
$\Delta_0^{\op}=\Ad_{\mathcal R_-}(\Delta_0^{\perp,\op})$ in this
dictionary. Since $\perp$ means transport by $\Rot_0^{-1}$,
composing with the half-turn changes the exponent to $+1$. Thus
\[
     \Delta_0^{\op}=\Ad_{\mathcal R_-}\Delta_0^{\Rot_0}.
\]
Transport by $\Rot_0^{-1}$ gives~\eqref{rep:co-conj}.
The counit assertion follows from the degrees.

The intertwining identity leaves the cocycle to prove. Set
\[
 L=\Tw_{0,12}(\Delta_0\otimes1)\Tw_0,\qquad
 R=\Tw_{0,23}(1\otimes\Delta_0)\Tw_0 .
\]
We record the support needed to compare them. The first legs
of $\Tw_0$ belong to the algebra generated by $p_{-r}$ for
$r>0$ and $\ell^+_0$. Indeed, before rotation the first legs
of $\mathcal R_-$ lie in the subalgebra generated by $f_n$,
$n\ge0$, and $\psi_r^{+,\perp}$, $r>0$
\cite[(5.5), Appendix~A.2]{RepFJMMFinite}.
The $f_n$ are successive commutators of $h_1$ with $f_0$ up to
scalars. Undoing the rotation takes $h_1,f_0$ to multiples of
$\ell^+_0,p_{-1}$ and the perpendicular Cartans to polynomials
in the negative Cartan modes. For the second legs the signs
are reversed by the half-turn.

Under $\Delta_0$ the first of these subalgebras stays in itself
in the first leg, the second in the last leg. This follows from
the two root coproducts and primitive Cartans. Thus in both $L,R$
the outer degrees satisfy
\[
            d_1\ge0,\quad m_1\le0,\qquad d_3\le0,\quad m_3\ge0 .
\]
Every nonconstant term has $m_1<0$ or $m_3>0$. For example in
$(\Delta_0\otimes1)\Tw_0$ the last degree fixes the original
tensor coefficient. Each split at fixed outer degrees is finite
by the one-sided Cartan expansions. Multiplication and inversion
are therefore defined in this pointed cone. The sum $-m_1+m_3$
is strictly positive off the unit.

For $x=\ell^+_0,\ell^-_0$ let $X=(\Delta_0\otimes1)\Delta_0(x)$.
The outer charges in these two tests are bounded and their outer
modes one-sided. At fixed outer degrees the signs bound the charge
splittings, and $-m_1+m_3$ bounds the number of nonunit factors in
either inverse. Thus the following products are defined for these
tests. Coassociativity of the transported coproduct gives
\[
 LXL^{-1}=RXR^{-1}
 =x\otimes1\otimes1+1\otimes x\otimes1+1\otimes1\otimes x
\]
since the two generators are primitive after transport. Hence
$R^{-1}L$ centralizes $X$, and $LR^{-1}$ centralizes the displayed
sum. Only the latter commutation is used below.

On a homogeneous component of nonzero mode degree,
$\operatorname{ad}\ell^\pm_0$ is injective. Applying $\Rot_0$
reduces this to $\operatorname{ad}p_{\pm1}$ on nonzero charge. In the triangular
shuffle decomposition of the double, the Cartan factor commutes
with $p_{\pm1}$ and the bracket on the root factors multiplies by
\[
 (Q^{\pm1}-1)\left(\sum_i z_i^{\pm1}-\sum_j w_j^{\pm1}\right).
\]
The upper and lower variables are independent. This is injective
on each summand by the two shuffle embeddings
\cite[Prop.~3.1]{RepFJMM} and the triangular decomposition
\cite[\S2.4]{RepFJMMFinite}.

Fix the three mode degrees in $LR^{-1}$. If $m_1<0$, take
the least first charge present. Commuting with the sum of the
three $\ell^-_0$ at one smaller first charge leaves only the
first-leg bracket, contradicting injectivity. If $m_3>0$ use
the greatest last charge and $\ell^+_0$. Only the unit remains.
\end{proof}

\subsubsection{The elliptic tensor and the framing}
\begin{theorem}\label{rep:co-miki}
At level $(0,0)$ the Miki rotation is compatible with the
completed coproduct up to the following counital two-cocycle.
With $\F$ from~\eqref{rp:miki:B} and $\JJ$ from~\eqref{rp:correction:J},
\begin{equation}\label{rep:co-T}
 \begin{aligned}
 \Tw_\omega&=(\F^{-1}\otimes\F^{-1})
       \big((\Rot_0\otimes\Rot_0)(\JJ)\,\Tw_0\,\JJ^{-1}\big),\\
 \Delta^{\Rot_\omega}&=\Ad_{\Tw_\omega}\Delta .
 \end{aligned}
\end{equation}
The identity holds in the indicated cone completion extended
coefficientwise in $\omega$. It also holds for
$\widetilde{\Rot}$ of Theorem~\ref{rp:toroidal:positive} with
the two moment pairs shared by total bidegree. The four successive
coproducts are $\Delta$, $\Delta^{\Rot_\omega}$, $\Delta^{\op}$
and $(\Delta^{\Rot_\omega})^{\op}$.
\end{theorem}
\begin{proof}
Under $\F$ the initial coproduct is $\Ad_{\JJ}\Delta_0$ by
Proposition~\ref{rp:correction:coprod}. To rotate it, first undo
$\JJ$, apply~\eqref{rep:co-conj}, and twist by the rotated $\JJ$.
The product in~\eqref{rep:co-T} is in precisely this order.
The inverse of a twist is a twist for the resulting coproduct,
and successive twists multiply with the last on the left.
Applying~\eqref{rep:co-coc} and Theorem~\ref{rp:correction:twist}
therefore proves the cocycle identity. Each elliptic coefficient
of the two outside factors is a finite sum of homogeneous tensors.
The dressing preserves degrees and is continuous coefficientwise.

The total bidegree of the tensor is zero. Hence it commutes with
the common moments, and the factors $x^d y^m$ cancel under
transport. The moment substitution~\eqref{rp:toroidal:rotation}
intertwines the total shifts. The square reverses the coproduct
since $\Rot_0^2$ interchanges the Cartan modes and takes $\JJ$
to $\JJ_{21}$. This proves the assertion about the four maps.
Their completions rotate with them. We do not multiply four
infinite series supported in incompatible cones.
\end{proof}

\subsubsection{Two rows in the particle representation}\label{rep:co-row}
There is a concrete way to see the change of tensor structure.
Transpose the matrices of the ordered rows, writing $X_i=V_i$
and letting $T_i$ replace $X_i$ by $QX_i$. Thus the coefficient
of an edge is on the left of the shift and $\trho$ reverses
products. At $\omega=0$ put $y=X_2/X_1$, $w=T_2/T_1$. The images
of the upper and lower zero modes are
\[
    H_1=T_1+R_0(y)T_2,\qquad H_1(T_1T_2)^{-1}.
\]
The one-row rotation on rational expressions is
$\mathfrak s(X_i)=T_i^{-1}$, $\mathfrak s(T_i)=X_i$.
It preserves $T_iX_i=QX_iT_i$. We apply it before expanding
each expression in a chamber.

Use normal ordering with all $X$'s to the left of the $T$'s,
denoted by colons. For a commuting power series $d(y,w)$,
$H_1{:}d{:}={:}d{:}(T_1+T_2)$ becomes
\begin{equation}\label{rep:co-two}
 d(y/Q,w)-d(y,w)+w\big(R_0(y)d(Qy,w)-d(y,w)\big)=0.
\end{equation}
The solution with $d(0,w)=1$ is symmetric in the two ratios.
In fact, with $b_j(y)=y^j/\prod_{a=1}^j(1-Q^a y)$,
\begin{equation}\label{rep:co-series}
 d(y,w)=\sum_{j\ge0}
   \left(\prod_{a=1}^j\frac{(1-tQ^{a-1})(1-Q^a/t)}{1-Q^{-a}}\right)
                       b_j(y)b_j(w).
\end{equation}
To check this, multiply~\eqref{rep:co-two} by $1-y$ and use
\begin{align*}
 (1-y)\big(b_j(y/Q)-b_j(y)\big)&=(Q^{-j}-1)b_j(y),\\
 (1-y)\big(R_0(y)b_j(Qy)-b_j(y)\big)
 &=(Q^j-1)b_j(y)\\
 &\quad +(1-tQ^j)(1-Q^{j+1}/t)b_{j+1}(y).
\end{align*}
Since $(1-Q^j w)b_j(w)=w b_{j-1}(w)$ for $j\ge1$,
successive terms cancel. Each positive $y$-degree in the
equation has invertible leading coefficient as a series in $w$.
The first two terms in $w$ are
\[
 d(y,w)=1+\frac{(1-t)(1-Q/t)}{1-Q^{-1}}
                  \frac{y}{1-Qy}\,w+O(w^2).
\]
The $w$-term moves one unit between rows. A diagonal operator
alone cannot make this change.

\subsubsection{The row intertwiner in arbitrary rank}
For a subset $I$ of the rows write
\[
 B_I(X)=\prod_{\substack{i<j\\i\notin I,\ j\in I}}R_0(X_j/X_i),
 \qquad H_r=\sum_{|I|=r}B_I(X)T_I .
\]
The two root zero modes now give $H_1,H_{N-1}H_N^{-1}$.
Let $\psi_N(X;Z\mid Q,t)$ be exactly the gauged series of
Noumi and Shiraishi \cite[(1.8), (1.9), (1.15), (1.19)]{NoumiShiraishi}.
Here $Z$ is a list of commuting spectral variables. Put
\begin{equation}\label{rep:co-row-D}
 \mathscr U_{N,0}={:}\psi_N(X;T\mid Q,t){:},\qquad
 J_N(X)=\prod_{i<j}j(X_i/X_j),\qquad
 \mathscr U_{N,\omega}
  =J_N(X)^{-1}\mathscr U_{N,0}J_N(T^{-1}).
\end{equation}
We take series in the successive ratios $X_{i+1}/X_i,T_{i+1}/T_i$
and allow finite translates of this cone at each elliptic order.
Products are computed by the quantum torus relations. Normal
ordering changes the scalar of a monomial and preserves its
exponents, so each coefficient is a finite sum. The constant
coefficient of $\mathscr U_{N,0}$ is one, making it invertible
in this completion.

\begin{proposition}\label{rep:co-row-result}
For the transposed normalized action on $N$ independent rows
one has
\begin{equation}\label{rep:co-row-int}
 \mathscr U_{N,\omega}\,\mathfrak s(\trho_\omega(a))
       =\trho_\omega(\Rot_\omega a)\,\mathscr U_{N,\omega}.
\end{equation}
The assertion is coefficientwise for finite expressions in
modes, completed in $\omega$. For a split into two consecutive
blocks the comparison of the assembled rotation with the two
separate rotations is
\[
 \mathscr U_{A\cup B,\omega}
       (\mathscr U_{A,\omega}\mathscr U_{B,\omega})^{-1}.
\]
The comparisons agree for either parenthesization of three blocks.
\end{proposition}
\begin{proof}
By the bispectral equations and symmetry of the gauged series
\cite[Theorems~1.2 and 1.4]{NoumiShiraishi},
\[
 \sum_{|I|=r} Z_I B_I(X)\psi_N(Q_I X;Z)
       =e_r(Z)\psi_N(X;Z),\qquad
 \psi_N(X;Z)=\psi_N(Z;X).
\]
Here $Z_I=\prod_{i\in I}Z_i$. The first equation in normal
order reads $H_r\mathscr U_{N,0}=\mathscr U_{N,0}e_r(T)$.
For the exchanged equation use
\[
 \mathfrak s(H_r)=\sum_{|I|=r}X_I B_I(T),
 \qquad
 \mathscr U_{N,0}\mathfrak s(H_r)=e_r(X)\mathscr U_{N,0}.
\]
Indeed moving $X_I$ to the left replaces each inverted ratio
$z^{-1}$ by $1/(Qz)$, and $R_0(1/(Qz))=R_0(z)$.
These identities for $r=1,N-1,N$ give precisely the cycle
\eqref{rp:miki:cycle} on $p_{\pm1},\ell_0^\pm$.
For $N=2$ the normalized series is~\eqref{rep:co-series}
by uniqueness. The equations on generators extend to products
in reverse order. In particular the rational expressions needed
before applying $\mathfrak s$ have chamber expansions after
rotation, by the displayed generator formulas.

For independent rows the edge ratios in~\eqref{rp:miki:gauges}
are obtained from $J_N(X)$ by $j(x)/j(Qx)=C(x)$. The
normalizing value at the zero signature drops out. Transposition
gives
\[
       \trho_\omega(a)=J_N(X)^{-1}\trho_0(\F a)J_N(X).
\]
Substitution proves~\eqref{rep:co-row-int}. For three blocks
both products of comparisons telescope to
$\mathscr U_{A\cup B\cup C,\omega}
 (\mathscr U_{A,\omega}\mathscr U_{B,\omega}\mathscr U_{C,\omega})^{-1}$.
No evaluation on a singular tensor product is needed.
\end{proof}

\paragraph{Comparison with the universal twist}
There is a change of expansion in identifying this operator with
the tensor of Theorem~\ref{rep:co-miki}. Write $\Tw_0^{(N)}$ for
the iterated twist, with $\Tw_0^{(1)}=1$. In particular,
\[
 \Tw_0^{(N)}=(\Tw_0^{(N-1)}\otimes1)
                (\Delta_0^{(N-1)}\otimes1)\Tw_0 ,
\]
where the superscript on $\Delta_0$ denotes the number of outputs.
On the transposed tensor of single rows a homogeneous mode of
degree $(d,m)$ is a scalar times $X^mT^d$. The natural expansion
of $\Tw_0^{(N)}$ is in
\[
                 X_{i+1}/X_i,\qquad T_i/T_{i+1}.
\]
Indeed for every proper prefix of the rows the sum of the mode
degrees is nonpositive and the sum of the charges is nonnegative.
For the induction use the description of the first leg of
$\Tw_0$ in the proof of Lemma~\ref{rep:co-cocycle}.
In an iterated coproduct of $\ell^+_0$ the negative Cartan
indices precede the single root that balances them, and
$p_{-r}$ is primitive. This proves the prefix bounds, with
finitely many terms at fixed prefix degrees. In the recursion
the last degree fixes the two-leg component, and the remaining
bounds give finite decompositions. The constant term in the
position ratios is one, since any nonconstant two-leg component
has strictly negative first mode degree.

After transposition,~\eqref{rep:co-conj} for $\ell^+_0$ says that
this tensor satisfies $H_1\mathscr U=\mathscr U e_1(T)$.
For a nonconstant position monomial $X^\alpha$ the coefficient
to divide by in the normal symbol equation is, up to sign,
\[
                     \sum_i (Q^{\alpha_i}-1)Z_i .
\]
It is a nonzero rational function. Hence the equation and the
constant term determine every coefficient rationally in $Z$,
by induction in total degree in the position ratios. This
uniqueness also holds in the fraction field of either formal
ratio ring. It identifies the two expansions of the same
coefficients of $\psi_N$. In particular one must reexpand
rational coefficients before passing between the chambers.
At each position degree first recover the rational coefficient,
then expand it in the opposite spectral ratios. For example
$(1-s)^{-1}$ gives $\sum_{n\ge0}s^n$ at zero and
$-\sum_{n>0}s^{-n}$ at infinity. The two series are never multiplied
in a common Laurent completion.

At elliptic order the successive twists in~\eqref{rep:co-T}
iterate in the same order. This follows by inserting the twist
of the intermediate coproduct in the recursion, where its inverse
cancels the preceding copy. Since the $p_m$ are primitive,
the iterated $\JJ$ is the product over pairs. On a single row
the symmetric dressing needs no gauge. The three factors after
transposition therefore give $J_N(X)^{-1}$, the trigonometric
tensor just identified, and $J_N(T^{-1})$, in that order.
This recovers~\eqref{rep:co-row-D} at every formal order.

\subsubsection{Meromorphic continuation and the descent test}
For continuation it is helpful to use the unsymmetrized dressing
$F$ of Section~\ref{rep:mirror}. Its rotation is $F^{-1}\Rot_0 F$.
For $0<|Q|,|\omega|<1$ put
\[
 L_\omega(x)=\prod_{a\ge1,\ b\ge0}
 \frac{(1-\omega^a Q^b tx)(1-\omega^a Q^b Qx/t)}
 {(1-\omega^a Q^b x)(1-\omega^a Q^b Qx)},\qquad
 W(X)=\prod_{i<j}L_\omega(X_i/X_j).
\]
\begin{corollary}\label{rep:co-cover}
In this normalization the normal symbol of the row intertwiner is
\begin{equation}\label{rep:co-symbol}
  W(X)^{-1}\,\psi_N(X;Z\mid Q,t)\, W(Z^{-1}).
\end{equation}
It is meromorphic on the multiplicative cover for every $N$.
For every $N\ge2$ its constant and simple-root coefficients in
the spectral ratios cannot descend in the positions with
common scalar automorphy at generic coupling.
\end{corollary}
\begin{proof}
Since $\F=\Ad_{B^{-1}} F$, replace $J_N$ by
$J_N\trho_0(B)^{-1}$ in the preceding proof. Up to a constant
independent of $X$ this is $W(X)$. Indeed, at $x=X_i/X_j$ the
pair logarithm is
\[
 \frac12\sum_{m>0}\frac{d_m b_m}{1-Q^m}
    \big(x^{-m}-x^m-x^m-x^{-m}\big)
 =-\sum_{m>0}\frac{d_m b_m}{1-Q^m}x^m
 =\log L_\omega(x).
\]
The constant cancels. Left multiplication by a function of
$X$ and right multiplication by a function of $T$ multiply the
normal symbol in the ordinary sense. The products converge
normally away from their divisors. Meromorphy of the middle
factor follows from \cite[(1.15), Theorem~1.6]{NoumiShiraishi}.
The generator identities continue as identities of meromorphic
symbols, since the finite shift equations use only finitely many
translates and the gauge factors cancel.

In two rows use~\eqref{rep:co-series}. More generally put
$w_i=Z_{i+1}/Z_i$ and $y_i=X_{i+1}/X_i$. Write $a_i$ for
the coefficient of $w_i$ alone in $\psi_N$. In the exchanged
first equation only the adjacent pair contributes a linear
term in the coefficients $B_I(Z)$. Thus
\[
 \big((Q^{-1}-1)X_i+(Q-1)X_{i+1}\big)a_i
           +(1-t)(1-Q/t)X_{i+1}=0 .
\]
The ratio of the $w_i$ coefficient in~\eqref{rep:co-symbol} to
its constant coefficient is therefore
\[
   L_\omega'(0)+
     \frac{(1-t)(1-Q/t)}{1-Q^{-1}}\,\frac{y_i}{1-Qy_i}.
\]
It has a single pole on $\mathbb C^\times$, so it cannot be
invariant under $y_i\mapsto\omega y_i$. A common scalar factor
in the positions cancels from this test.
\end{proof}
\subsubsection{A split at the dominant signatures}
For the particle modules one can compare a split directly without
specializing an infinite series of shifts. Let $N=m+n$ and write
$\mu=(\alpha,\beta)$ with $\alpha_m\ge\beta_1$.
For normalized modes take the inclusion
$P_\mu^\omega\mapsto P_\alpha^\omega\otimes P_\beta^\omega$.
The first block has its anchors multiplied by $t^n$. Thus it
carries the additional character $t^{nk}$ on degree $(d,k)$.
Evaluate the pair factors in~\eqref{rp:toroidal:modes} before
specialization. No denominator vanishes between distinct rows
at these anchors, and at $\alpha_m=\beta_1$ the two forbidden
moves across the cut have factor $R_\omega(1/t)=0$.
Consequently the ordered action preserves the indicated image.

Write $v_\mu=P_\mu^0/G$ in each rank. The corresponding inclusion
on the rotated side is
\[
 v_\mu\longmapsto
 \frac{J_\mu}{J_\alpha J_\beta}\,v_\alpha\otimes v_\beta,\qquad
 \frac{J_\mu}{J_\alpha J_\beta}
 =\prod_{i\le m<j}\frac{j(V_i/V_j)}{j(t^{j-i})}.
\]
Indeed the two inclusions then commute with the intertwiners
of Theorem~\ref{rp:miki:inter}, by cancellation of the internal
pair factors. The character becomes $t^{-nd}$ on the first
rotated block, since $(d,k)$ rotates to $(-k,d)$.
For three blocks both composites multiply the same cross pairs
once. For example, in the split $1+1$ with $\mu=(a,b)$, the
coefficient is
\[
 \frac{j(tQ^{a-b})}{j(t)}=
 \prod_{\ell=1}^{a-b}
 \left(\frac{R_0(t^{-1}Q^{-\ell})}
            {R_\omega(t^{-1}Q^{-\ell})}\right)^{1/2}.
\]
At $a=b$ it equals one. The two moves leaving the dominant cone
have zero coefficient before interchanging the representations.
This argument uses the transported action on the indicated
image. Specializing arbitrary meromorphic tests still requires
avoiding their poles.

\paragraph{Scope}
We have a meromorphic symbol and a formal tensor comparison.
An operator on an analytic space of states requires a summation
domain. Descent under more general changes of frame that mix
the coefficients, and gluing over both parameter curves, remain
open. In particular~\eqref{rep:co-symbol} concerns the rotation
of the ordered modules. The correction~\eqref{rp:miki:E} is
still needed for the two specified particle Hamiltonian families.
\par\endgroup

%% file: sections/rep-46-updates.tex
\subsection{Collisions and the interlacing transform at ovals 4 and 6}
\label{rep:46-transform-global}

Two different orderings enter the comparison. The permutation
representation keeps track of the reflections in the particle
coordinates. The orderings of the spectral divisor carry the exchanges
of the marks. At a double point the latter space has a first derivative
as well as a value. Keeping both orderings gives a local integral
transform through collisions. We then examine which periods of this
transform descend.

Write $Y_a=e^{x_a}$, $u_i=c_i/h$, $k=g/h$ and
$\omega=e^{2\pi i\tau}$, with $h\ne0$. We use
$E=\mathbb C/(\mathbb Z+\tau\mathbb Z)$ and the Kronecker function
$\Phi$ with residue one in its first argument. For the interlacing
integral we take $h,k>0$. Genericity in $k$ below excludes the indicated
countable sets of resonances.

\subsubsection{Reflections at a particle collision}

Let $P_{ab}$ act by transposition in the regular representation of
$S_N$ and let $s^x_{ab}$ interchange arguments. Put
$S^x_{ab}=P_{ab}s^x_{ab}$. In two variables write $d=x_1-x_2$,
$s(d)=-d$ and $P=P_{12}$. The normal connection is
$\partial_d+kP/d$. On simultaneous invariants $Ps f=f$, its square
combined with the singular potential gives
\[
 -h^2(\partial_d+kP/d)^2 f+\frac{g(g-h)}{d^2}f
 =-h^2\left(\partial_d^2+\frac{2k}{d}\partial_d s
                     +\frac{k}{d^2}(1-s)\right)f .
\]
Indeed for $f=a(d)+d\,b(d)$ with $a,b$ even the expression in
parentheses gives
\[
 a''+2ka'/d+d\bigl(b''+2(1-k)b'/d\bigr).
\]
Both terms are regular. This explains why one must form the products
before taking a component of an invariant section.

\begin{proposition}\label{rep:46-regular-action}
The matching Hamiltonians of Theorem~\ref{rep:46-transfer} with
$h\partial_{x_a}$ replaced by
\[
 \nabla_a=h\partial_{x_a}+g\sum_{b\ne a}\frac{P_{ab}}{x_a-x_b}
\]
commute and preserve regular simultaneous invariants near $x=0$.
There is also a realization over the ordered elliptic product. Fix
distinct auxiliary points $t_i$ of $E$ with chosen lifts and let $L_t$
have multipliers $1,e^{-2\pi i t}$. On
$\bigoplus_{\alpha\in S_N}\boxtimes_a L_{t_{\alpha_a}}$, use
\begin{equation}\label{rep:46-ell-connection}
 (\nabla_a F)_\alpha=h\partial_{x_a}F_\alpha+
 \frac{g}{2\pi i}\sum_{b\ne a}
 \Phi\left(\frac{x_a-x_b}{2\pi i},t_{\alpha_a}-t_{\alpha_b}\right)
 F_{\alpha(ab)}.
\end{equation}
Both connections can have poles on the diagonals. In each
realization the ordered generators, which include the reflection
terms, preserve regular germs.
The block action extends by summing over assignments of the auxiliary
labels to the blocks and adding the mixed terms of the generators.
This prescription is compatible with refinement.
\end{proposition}

\begin{proof}
The multiplier of the Kronecker function changes the reflected
summand's multiplier to the required one in each slot. The connection
is flat. The derivative terms cancel in each pair, disjoint pairs
commute, and each three-cycle reduces after relabeling to
\[
 \Phi(x,d)\Phi(y,d+e)-\Phi(x+y,d+e)\Phi(x,-e)
                         -\Phi(y,e)\Phi(x+y,d)=0 .
\]
The residues at $x=0,-y$ cancel and the common flat line in $x$ is
nontrivial. The logarithmic formula follows directly from partial
fractions and $[P_{12},P_{13}+P_{23}]=0$.

Write $i'=N+1-i$, $a=i'$ and let $\varepsilon_{ba}$ equal one for
$b<a$ and zero otherwise. In a chart with equal lifts at each collision
the ordered generators in the opposite action of
Theorem~\ref{rep:46-sheaf} are
\begin{equation}\label{rep:46-germ-D}
 D_i=\nabla_a+g\sum_{b\ne a}
       \left(\varepsilon_{ba}-\frac{Y_a}{Y_a-Y_b}\right)S^x_{ab}.
\end{equation}
Flatness, covariance and the Leibniz rule justify the substitution
in the localized algebra. In particular the $D_i$ commute.
The polar part of each pair combines to
$g P_{ab}(1-s^x_{ab})/(x_a-x_b)$, regular on germs.

For the spherical formula fix a generic wall $x_a=x_b$. Group terms
with both indices unpaired with those containing their common edge.
The two-variable calculation applies to $\nabla_a\nabla_b$ plus its
potential. For the regular matrix remainders $B_a,B_b$ of the two
connections the extra possible residue is
$g(P_{ab}B_b-B_aP_{ab})$, zero on the wall by covariance.
If exactly one of the two carries a derivative, the two terms
interchanged by $(ab)$ have opposite residues and their remaining
coefficients agree on the wall. All other terms are regular. Normality
now gives regularity at multiple intersections. A local horizontal
frame off the walls reduces commutativity to the scalar case.
Evaluation in the identity component of simultaneous invariants
retains every ordered germ, the other components being its permuted
values. Finally an iterated partition of the auxiliary list amounts
to a single assignment to the smallest blocks. Each pair occurs once,
including its reflection. Thus both refinements give the same operators.
\end{proof}

For generic $k$ the two connections are locally equivalent at a
collision. Indeed, after division by $h$, contract their difference
$B$ with the radial field $R$ about the collision point. The
logarithmic model uses the singular pairs in each cluster. Its radial
residue is $T=k\sum P_{ab}$ over these pairs. The degree $m>0$ terms of
the gauge with $U_0=I$ solve
\[
 (m+\operatorname{ad}T)U_m=-\bigl((\iota_R B)U\bigr)_m .
\]
Exclude the zeros of these determinants. The inverses are $O(1/m)$,
so comparison with a convergent scalar series proves convergence.
Flatness gives the homogeneous radial equation for the remaining
connection error, a one-form of positive radial degree in logarithmic
coordinates. Its degree-zero residues agree, so the same recursion
forces the error to vanish. Uniqueness gives equivariance under the
cluster permutations. These constructions retain the mixed reflections
which are absent in the scalar restriction of
Section~\ref{rep:cm-strata}.

\subsubsection{The scheme of orderings}

Let $\pi:E^N\to\operatorname{Sym}^N E$ forget the order. Keep the
scheme structure of
\[
 \mathbb C^N_u\times_{\operatorname{Sym}^N E}E^N_y,\qquad
 \sum_i[u_i]=\sum_j[y_j].
\]
For marks $z$ use the line of~\eqref{rep:cm-P-all} on the second list,
in the convention
\[
 \mathcal M_z(y)=\bigotimes_{j=1}^N
 \left(\mathcal P(y_j,-z_j)\otimes
       \mathcal P(-(j-1)(y_j+z_j),k)\right).
\]
Locally, successive choices of the roots of a monic polynomial of
degree $r$ use monic equations of degrees $r,r-1,\ldots,1$. Including
the shuffles of the distinct clusters makes $\pi$ finite flat of
degree $N!$. In particular the direct image of the line is locally free.

\begin{proposition}\label{rep:46-ordering}
The checked exchanges of Theorem~\ref{rep:cm-exchange} extend across
all collisions of the labels for generic mark differences and commute
with the ordered action in $u$ with marks transported. An internal
string of differences $k$ in each block $A$ gives an invariant
summand of rank $N!/\prod_A |A|!$.
\end{proposition}

\begin{proof}
Write $v=z_i-z_{i+1}$, $d=y_i-y_{i+1}$ in compatible lifts.
The map to $\mathcal M_{s_i z}$ is
\begin{equation}\label{rep:46-order-A}
 \mathcal A_i(v)=\frac{\Phi(d,v)-\Phi(d,k)}{\Phi(v,k)}
   +\frac{d\Phi(d,k)}{\Phi(v,k)}\frac{1-s_i^y}{d}.
\end{equation}
Both coefficients are regular in $d$ at zero. The divided difference
is taken before restriction to the fiber. It preserves the ideal of
the fiber since that ideal is generated by symmetric functions.
Similarly $(1-s_i^u)/(h(u_i-u_{i+1}))$ acts in the first list,
which also carries permutations and unit translations. The two sets
of operations commute. All braid, inversion and block identities
extend from the distinct locus by local freeness wherever their
coefficients are defined. At $v=k$ the common kernels in each string
are the invariants in the compatible string frame, by
\eqref{rep:46-order-A}. Averaging splits them, so their ranks can be
read on a reduced fiber. On a division cover one pulls back the label
list to $u/n$. The unit translations there become $n$-fold translations
in $u$ and the divided differences acquire a factor $n$.
\end{proof}

For example, if $N=2$ and $a=u_1-u_2$, the local ring after suppressing
the center is $\mathbb C\{a\}[d]/(d^2-a^2)$. At $a=0$ the class of
$d$ contributes $2/\Phi(v,k)$ to the constant coefficient of its
image. Passing to the reduced point would lose this entry.

\subsubsection{An ordered integral at the full collision}

Use the logarithmic frame in~\eqref{rep:46-germ-D}. Abbreviate
$P_i=P_{i',(i+1)'}$, $S_i^x=P_i s^x_{i',(i+1)'}$ and write
$d_i=u_i-u_{i+1}$. In the undressed action $\rho_7$ we have
\[
 S_i^c=s_i^c+\frac{k}{d_i}(1-s_i^c),\quad
 (\pi^cf)(c)=f(rc),\quad rc=(c_2,\ldots,c_N,c_1+h).
\]
Let $E_c$ and $e_x$ be the finite group averages for $S_i^c$ and
$S_i^x$, respectively. Put
\[
 \widehat W_N=1-E_c+W_NE_c,\qquad
 \rho_4=\widehat W_N\rho_7\widehat W_N^{-1},
\]
with the tail order of Theorem~\ref{rep:46-action}. We work
coefficientwise in $\omega$ for this ordered construction.
The scalar integral will also give a convergent transform below.

Put $n=N!$ and fix the generic parameters. For regular column germs
with $n$ entries at $x=0$, let $\mathcal J_{\le m}$ be the dual of
their Taylor polynomials through total degree $m$. We regard these
duals as an increasing family by precomposition with truncation.
Write $\mathcal J_{\rm fin}=\bigcup_{m\ge0}\mathcal J_{\le m}$.

\begin{theorem}\label{rep:46-jet-integral}
For generic $k$, on a neighborhood of a permutation and integral
translation orbit of $u$ with $u_i-u_j\notin\pm k+\mathbb Z$ for
$i\ne j$, there is a kernel $\mathcal K^{\mathrm{reg}}_\omega(c,x)$ regular at
$x=0$ with invertible initial matrix $V(c)$. For each ordered word $P$,
\[
 \rho_4(P)_c\mathcal K^{\mathrm{reg}}_\omega=\rho_X^{\mathrm{op}}(P)_x\mathcal K^{\mathrm{reg}}_\omega,
\]
where the opposite action is \eqref{rep:46-anti} with
\eqref{rep:46-germ-D} and the simultaneous reflections.
The integral on finite jet functionals, represented by row-valued
principal parts $\eta$, is
\begin{equation}\label{rep:46-local-integral}
 \eta\longmapsto\frac1{(2\pi i)^N}
       \oint\eta(x)\mathcal K^{\mathrm{reg}}_\omega(c,x)\,dx_1\cdots dx_N .
\end{equation}
It induces an $\omega$-adically continuous isomorphism of
$H_N^{\rm gr}[[\omega]]$-modules
\[
 \mathcal J_{\rm fin}[[\omega]]
 \xrightarrow{\ \sim\ }
 \widehat W_N\!\left[
    \bigl(\mathbb C[c_1,\ldots,c_N]^{1\times n}[[\omega]]\bigr)V(c)
                  \right].
\]
On the left $P$ acts by precomposition with $\rho_X^{\rm op}(P)$.
At each order in $\omega$ the jet order and polynomial degree are
finite. They may grow with the order. Each contour integral uses
only the finite principal parts at that order.
The trivial auxiliary component of the spherical projection gives
the interlacing wave before the scalar Vandermonde gauge.
\end{theorem}

\begin{proof}
First solve $D_iG^0=c_iG^0$, $G^0(c,0)=I$ by prescribing
$(D^\alpha G^0)(0)=c^\alpha I$. In each degree $m$ the map from
homogeneous terms to these values for $|\alpha|=m$ is square and
polynomial in $k$. At $k=0$ it is the reversed Taylor map with
nonzero factors $h^m\alpha!$. Exclude the zeros of its determinant
in each degree. The recursion is triangular and commutation implies
that every jet of $(D_i-c_i)G^0$ vanishes. For convergence keep all
permutations of $rx$ and sum the equations after multiplication by
$rx_{i'}/h$. Pair cancellation gives
\[
 (r\partial_r+T)G^0(c,rx)=B(r,x,c)G^0(c,rx),\qquad
 T=k\sum_{a<b}P_{ab}(1-s^x_{ab}).
\]
Here $B$ is analytic, vanishes at $r=0$ and is affine in $c$.
Off the resonances of $m+T$, $m>0$, its inverse has norm $O(1/m)$.
A scalar majorant for the recursion with
$\|B_j\|\le C^j(1+\|c\|)$ is $(1-Cr)^{-C'(1+\|c\|)}$ after increasing
the constants. This proves local convergence.

Choose $V$ satisfying
\begin{equation}\label{rep:46-initial}
 V(s_i c)=\frac{d_iP_i-k}{d_i-k}V(c),\qquad
 V(rc)=P_{N-1}\cdots P_1 V(c).
\end{equation}
To see consistency, the transports on solutions are
$(d_i S_i^x-k)/(d_i-k)$ and
$\pi^x=S_{N-1}^x\cdots S_1^x Y_N$.
Indeed $D_i S_i^x=S_i^xD_{i+1}+g$ and the cyclic relations follow
from~\eqref{rep:46-anti}. The first transport is the opposite image,
on a joint solution, of the localized element
\[
 (w_i-w_{i+1}-g)^{-1}\big((w_i-w_{i+1})S_i-g\big)
\]
acting by bare transposition in $c$. These transports satisfy the
affine permutation identities, hence so do their values at zero.
A stabilizer is conjugate to a product of symmetric groups on equal
entries, where the transport at the center is the identity. Average
the constant identity frame locally over the finite stabilizer and
propagate by~\eqref{rep:46-initial}. This gives an invertible frame
fixing the trivial vector. By uniqueness $G=G^0 V$ satisfies
$S_i^xG=S_i^cG$ and $\pi^xG=\pi^cG$, also at coincident labels.

Now $E_cG=e_xG$ by averaging reversed words. Set
$\mathcal K^{\mathrm{reg}}_\omega=\widehat W_N^c G$. Its value at zero is $V$,
since $e_xG(c,0)$ is invariant under the label transports and
$W_N1=1$. Conjugating gives the ordered equations. The positive small
circles in~\eqref{rep:46-local-integral} extract Taylor coefficients.
For each $m$ the triangular calculation gives a basis
$\ell(D^\alpha\,\cdot\,)(0)$ of $\mathcal J_{\le m}$, with
$|\alpha|\le m$ and $\ell$ running through the coordinate rows.
Its images are $\widehat W_N[c^\alpha\ell V(c)]$. Undoing the
dressing and removing $V$ on the right recovers the polynomial
rows coefficient by coefficient. This proves the asserted
isomorphism and continuity of its inverse.

To check stability, each $D_i$ lowers the order of vanishing by
at most one by~\eqref{rep:46-germ-D}. The reflections and
multipliers $Y_a^{\pm1}$ preserve the order filtration. Thus
precomposition preserves finite jets. On the other side, before
dressing,~\eqref{rep:46-initial} gives for a polynomial row $p$
\begin{align*}
 S_i^c(pV)&=\left((s_i^c p)P_i+
                  k\,\frac{p-s_i^c p}{d_i}\right)V,\\
 \pi^c(pV)&=p(rc)P_{N-1}\cdots P_1 V .
\end{align*}
The quotient is polynomial. Multiplication by $c_i$ and the
inverse cyclic step preserve polynomial rows as well. The ordered
equations intertwine the two actions after dressing, and every
coefficient of a product in $\omega$ uses only finitely many terms.

On the trivial line $\nabla_a$ is $h\partial_{x_a}$ conjugated by
$|\Delta(x)|^k$. Thus $e_xG$ there and $F_{N,0}$ in
$A=-x/h$ solve the same spherical equations with constant term one.
A first nonzero homogeneous difference would be symmetric and killed
by all the leading degree-lowering elementary symmetric polynomials
in the $D_i$. At $k=0$ there is no such term in positive degree by the
pairing $p(\partial)q(0)$, since the elementary symmetric polynomials
generate the positive invariant ideal in the invariant ring. In
each degree exclude the zeros of a corresponding full-rank minor.
This proves uniqueness. Theorem~\ref{rep:46-action} now gives
$F_{N,\omega}$ on dressing. The corrected observables transfer by
Theorem~\ref{rep:46-transfer}, with~\eqref{rep:46-heat} for bare
quadratic multiplication.
\end{proof}

\subsubsection{Why the completion is taken in the elliptic parameter}
\label{rep:46-jet-completion}
There are two obstructions to allowing infinitely many jet orders
in a single coefficient. First, the triangular change of basis in
Theorem~\ref{rep:46-jet-integral} need not be continuous on the
product of the ordinary Taylor coefficient spaces. Take $N=2$,
$h=1$, $\omega=0$, $c=0$ and generic nonintegral $k>0$. On the
trivial auxiliary line restrict the spherical mean to
$(x_1,x_2)=(d/2,-d/2)$ and call it $A(d)$. Its initial value is
one. The relative equation~\eqref{rep:46-matching} for $d^k A(d)$
has zero energy. Since $Y_1Y_2/(Y_1-Y_2)^2=1/(4\sinh^2(d/2))$,
\[
 A''+\frac{2k}{d}A'
 =k(k-1)\left(\frac{1}{4\sinh^2(d/2)}-\frac{1}{d^2}\right)A,
 \qquad
 A(d)=1-\frac{k(k-1)d^2}{24(1+2k)}+O(d^4).
\]
If $A$ were a polynomial, the meromorphic identity would force
it to vanish at every nonzero $2\pi i l$, $l\in\mathbb Z$, to
cancel the double poles. Thus infinitely many even coefficients
$a_{2m}=[d^{2m}]A$ are nonzero. Along these degrees the tests
$[d^{2m}]/a_{2m}$, preceded by the indicated projection and
restriction, tend to zero in the product topology. Their images
all give one on the trivial vector at $c=0$. This evaluation uses
only the constant coefficient of the polynomial row after removal
of $V$, since $V$ fixes that vector. Hence no continuous extension
in ordinary coefficient coordinates can agree with the integral.

Second, even the product in the $D^\alpha$ basis, identified with
unrestricted formal rows in $c$ after removing the frame and
dressing, cannot carry the prescribed ordered action. Put
$z=N^{-1}\sum_i c_i$ and $T=(\pi^c)^N$. On the undressed rows
\[
 T z T^{-1}=z+h .
\]
Indeed $r^N$ adds $h$ in all coordinates and the permutation
matrix in the cyclic step has $N$th power equal to the identity.
On formal rows at the origin multiplication by $z$ fails to be
surjective, whereas $z+h$ is a unit. The two multiplications
cannot be conjugate. This obstruction is algebraic and holds
independently of the topology.

\subsubsection{Lift changes and the ordered solutions}

Suppose $k$ is real irrational and satisfies the preceding genericity
conditions on the coupling. Even at a resonant label divisor one can choose a lift
where $V$ is invertible and continue it holomorphically to every
integral translate. The choice matters. At $d_i=-k$ the first
transport in~\eqref{rep:46-initial} is $(I+P_i)/2$ and loses the
negative eigenspace of $P_i$. Put $b=k-1$. On the cylinder $\mathbb C/\mathbb Z$
join labels differing by $\pm k$ modulo $\mathbb Z$. In each connected
component take lifts $A_j=\alpha+m_j b$ with $m_j\in\mathbb Z$,
grouping equal labels. The heights are consistent since $b$ has
infinite order. The only differences in $\pm k+\mathbb Z$ are
$\pm b$. Start with the local stabilizer average at these lifts.

For a pair $A_r-A_s=b$ at a later stage with entries $A_i+l_i$,
track $l_r-l_s$ plus one if $r$ precedes $s$. A cyclic move preserves
this integer. A swap with pole $d_i=k$ would decrease it from two to
one. To reach any prescribed translates and order, join auxiliary
points in $(0,1)$ decreasing in the starting order by straight paths
to $l_i+t_i$ with $t_i\in(0,1)$ decreasing in the target order. Sort
by decreasing fractional parts along the path. Generic endpoints
separate the crossings. Integer crossings give cyclic moves, and
integer differences give adjacent swaps. The tracked integer is one
plus the floor of the difference of the two auxiliary coordinates.
It is monotone and starts at zero or one, hence the forbidden swap
never occurs. The path identities on the generic set give agreement
as germs. The resulting frame need only be invertible at the chosen
evaluation lift. Dressing is regular coefficientwise there since the
tail actions use divided differences on the corresponding symmetric
germs.

For a local equation of the divisor use root coordinates $Z_j$,
for instance $Z_j=e^{2\pi i u_j}$ in compatible lifts. Successive
monic division starting with the last slot gives a basis $Z^\nu$,
$0\le\nu_i<i$, of the ordering algebra. On separate sheets let
$M_{\sigma\nu}=(Z^\sigma)^\nu$. If $D_\sigma$ are the transition
factors of $\mathcal M_z$ between two such charts, the changes on
ordering coefficients and on solution values are respectively
\begin{align}
 T_{\beta\alpha}&=M_\beta^{-1}\operatorname{diag}(D_\sigma)M_\alpha,
 \nonumber\\
 \mathcal G_{\beta\alpha}(x)&=
 \mathcal K^{\mathrm{reg}}_\omega(hu_\beta,x)\,T_{\beta\alpha}\,
 \mathcal K^{\mathrm{reg}}_\omega(hu_\alpha,x)^{-1}.
 \label{rep:46-jet-glue}
\end{align}
Here sheets are matched before evaluating $D_\sigma$. The first
formula extends by freeness of both bases. In the second formula
one recovers the invariant coefficient column of a solution by
evaluation at zero and multiplication by $V^{-1}$ at the chosen lift.
Thus the ordered equations pass through that column. Cancellation
on triple overlaps proves descent of this bundle of solutions, with
the marked exchanges conjugated by the endpoint matrices. This
uses the formal dressing over the fixed label curve, or its analytic
germs wherever convergent. It makes no identification between
arbitrary modules at different evaluation points.

The geometry of the coefficient bundle can be seen on a single
fiber of the Abel map. Fix the sum of the labels. The unordered
fiber is $\mathbb P^{N-1}$ and its ordered inverse image is a
translate of $A=\ker(E^N\to E)$ for the addition map. Denote the
finite map by $\pi_A$ and put $H=\pi_A^*\mathcal O(1)$.

\begin{proposition}\label{rep:46-Abel-split}
Suppose the $z_j+(j-1)k$ are not all equal in $E$. On each Abel
fiber the ordering bundle is
\[
 (\pi_A)_*(\mathcal M_z|_A)=
 \bigoplus_{r=1}^{N-1}\mathcal O(-r)^{\,N a_{N-1,r-1}},
\]
where $a_{m,j}$ counts permutations of $m$ letters with $j$ descents.
In ranks two and three the splittings are $\mathcal O(-1)^2$ and
$\mathcal O(-1)^3\oplus\mathcal O(-2)^3$, respectively.
\end{proposition}

\begin{proof}
The restriction $M=\mathcal M_z|_A$ is a nontrivial flat line by
the hypothesis on the marks. The cohomology of the $l$th twist
equals that of $M\otimes H^l$. For $l>0$ higher cohomology vanishes
by ampleness and the trivial canonical bundle. For $l<0$ apply
duality. At zero all cohomology vanishes by the product decomposition
$A\simeq E^{N-1}$. The vanishing of intermediate cohomology for all
twists gives the splitting criterion on projective space. Indeed the
hyperplane sequence gives the corresponding vanishings on a
hyperplane. Induct from the splitting on $\mathbb P^1$, lift the
summand maps by $H^1$ vanishing, and use that their determinant is
constant and nonzero on the hyperplane. Since $H^{N-1}=N!$,
Riemann-Roch gives $h^0(M\otimes H^l)=N l^{N-1}$ for $l>0$. Applying
$t\partial_t$ successively to $(1-t)^{-1}$ gives the numerator
$N\sum_{r=1}^{N-1}a_{N-1,r-1}t^r$ over $(1-t)^N$, proving the
multiplicities.
\end{proof}

\subsubsection{The compact biextension and its relative direct image}
\label{rep:46-relative-image}

Why introduce a coordinate conjugate to the winding? Under a change
of the position lift the label changes by $b$. A change of the mark
lift detects this translation. A second coordinate supplies the
missing factor when the two changes are made in the opposite order.

Use coordinates $T=(X,u)$, $V=(\xi,z)$ and put
\[
 \Pi=\begin{pmatrix}\tau&0\\ b&\tau\end{pmatrix},\qquad
 S_b=\mathbb C^2/(\mathbb Z^2+\Pi\mathbb Z^2),\qquad
 \widehat S_b=\mathbb C^2/(\mathbb Z^2+\Pi^{\mathsf t}\mathbb Z^2).
\]
Here $x=2\pi i X$ and $X$ denotes a coordinate in this construction.
For translations by $m+\Pi n$ and $m'+\Pi^{\mathsf t}n'$ the inverse
Poincar\'e line has multiplier
\[
 \exp 2\pi i\big(n\cdot V+n'\cdot T+(n')^{\mathsf t}\Pi n\big).
\]
Composition changes the exponent only by $2\pi i$ times an integer.
With first multipliers normalized to one, changing exponential
gauges adds $\Pi^{\mathsf t}\mathbb Z^2$ to the logarithms of the
remaining characters in units of $2\pi i$. This identifies the dual
torus. With $\kappa_j=(j-1)k$ take the product $\mathcal L$ of
\[
 \mathcal L_j=\mathcal P_b^{-1}(T_j,V_j)\otimes
 \mathcal P_b^{-1}(T_j,(0,\kappa_j))\otimes
 \mathcal P_E^{-1}(z_j,\kappa_j).
\]
The translations $(X_j,u_j)\mapsto(X_j+\tau,u_j+b)$ and
$(\xi_j,z_j)\mapsto(\xi_j+b,z_j+\tau)$ have factors
$e^{2\pi i\xi_j}$ and $e^{2\pi i(u_j+\kappa_j)}$. Either order
contributes the same extra $e^{2\pi i b}$. The second periods in
$u_j$ and $\xi_j$ alone have factors $e^{2\pi i(z_j+\kappa_j)}$
and $e^{2\pi i X_j}$.

\begin{proposition}\label{rep:46-relative-jets}
Let $q$ quotient the dual factors by the kernel of addition of the
$\xi$ curves, retaining $\Xi=\sum_j\xi_j$ and the marks. Write
$r=N-1$ and
\[
 A_m=\mathbb C[\epsilon_1,\ldots,\epsilon_N]/
 \bigl(\textstyle\sum\epsilon_j,(\epsilon_1,\ldots,\epsilon_N)^{m+1}\bigr).
\]
Over $A_m$ twist $\mathcal L$ by the product of
$\mathcal P_b^{-1}((-\epsilon_j/(2\pi i),0),V_j)$, obtaining
$\mathcal L_\epsilon$. Then
\[
 Rq_*\mathcal L_\epsilon=
 i_{\epsilon,*}(\mathcal L_D\otimes A_m)[-r],\qquad
 i_\epsilon:\quad X_j=X+\epsilon_j/(2\pi i),
\]
where $\mathcal L_D$ is the descended line on the common position
diagonal, with a choice of invariant volume on the integration torus.
Thus the integral gives all relative normal jets there. Ordering the
labels contributes $N!$ coefficients per monomial, including the
derivatives at repeated labels.
\end{proposition}

\begin{proof}
For two particles write $\xi_1=w$, $\xi_2=\Xi-w$, $w=s+\tau t$.
The second multiplier in $w$ is $e^\delta$ with
$\delta=x_1-x_2-\epsilon_1+\epsilon_2$. Removing $e^{\delta t}$
from a relative Dolbeault representative changes the differential
on the Fourier mode $(a,l)$ to multiplication by
$\delta+2\pi i(l-\tau a)$ in the frame $\bar\partial t$.
Near $\delta=0$ all nonconstant modes admit contracting inverses
of polynomial growth. The remaining complex is
$\mathcal O\xrightarrow{\delta}\mathcal O$. Its top class is the
constant Fourier coefficient modulo $\delta$.

For general $N$ use the $r$ pairs of slots $(+j,-N)$. The same
contraction leaves the cochain Koszul complex of
$x_j-x_N-\epsilon_j+\epsilon_N$, $j<N$. They form a regular sequence
over $A_m$ by translation of independent coordinates. Away from the
common diagonal at least one of the flat lines on the integration
torus is acyclic. On the graph the twisted first arguments are all
$(X,u_j)$ and the remaining multipliers descend. The equations identify
$\epsilon_j=x_j-N^{-1}\sum_i x_i$ in common lifts. The construction
commutes with truncation. The final assertion follows from
Proposition~\ref{rep:46-ordering}.
\end{proof}

This direct image is computed in the ambient position space.
Taking a derived fiber on its support retains the higher Tor
groups. For $m=0$, $N=2$ the two-term complex on the diagonal has
zero differential. The jet interpretation uses finite normal
thickenings before any such specialization.

Multiplication by the matrix $\mathcal K^{\mathrm{reg}}_\omega(hu,\epsilon)$ modulo
$(\epsilon)^{m+1}$ now transports the integrated coefficient columns
to solution values by~\eqref{rep:46-jet-glue}. One uses the
biextension factors for $D_\sigma$. The cocycle proof is unchanged.
Only the columns with constant initial data in $\epsilon$ specify
the horizontal solutions. To evaluate an operator of order $j$ on
their $m$-jets one may need the $(m+j)$-jets. Translated supports
can also be obtained by twisting by
$\prod_j\mathcal P_b^{-1}(-A_j,V_j)$ with $A_j=(a_j,\alpha_j)$.
Then the support is $X_j-a_j=X$ and the ordering uses
$u_j-\alpha_j$. This requires the vertical offsets $\alpha_j$.

\begin{proposition}\label{rep:46-compact-obstruction}
Let $\Lambda=\mathbb Z+\tau\mathbb Z$ and assume
$lb\notin\Lambda+\tau\Lambda$ for every integer $l>0$.
On the full compact product the line $\mathcal L$ admits no nonzero
meromorphic section. At generic marks the same obstruction rules
out a meromorphic exchange matrix between the split ordering lines
there.
\end{proposition}

\begin{proof}
For a line $M$ on $S_b$ of degree $d$ on the vertical curve $E_u$,
consider $T\mapsto (t_T^*M\otimes M^{-1})|_{E_u}$ in
$\operatorname{Pic}^0(E_u)$. Its lifted derivative is periodic,
hence constant, and the restriction to the vertical curve is
multiplication by $\pm d$ by the Abel map. A lift $aX\pm du$ must
have $a\in\Lambda$ and $a\tau\pm db\in\Lambda$. Thus $d=0$.
Applying this to each polar divisor with the other variables fixed
shows that a general vertical curve avoids that divisor. A meromorphic
section would restrict there to a holomorphic section of a nontrivial
degree-zero line, since the vertical character is $z_j+\kappa_j$
up to sign. For an adjacent exchange the two weights
$\{z_i+\kappa_i,z_{i+1}+\kappa_{i+1}\}$ change generically even as
an unordered pair. Each matrix entry between two sheets has at least
one nontrivial vertical Hom line. The same argument applies.
\end{proof}

There is a compact smooth pairing. For real $b,k$ take smooth
sections $f(P,y;z)$ of $\mathcal M_z(y)$ compactly supported in
lifted positions $P\in\mathbb C^N$. With $\xi=s+\tau t$ define
\begin{align*}
 (\mathcal Zf)(X,u;\xi,z)&=
 \sum_{m,n\in\mathbb Z^N}e^{2\pi i(n\cdot s+(X+m)\cdot t)}
          f(X+m-\tau n,u-bn;z),\\
 f(X,u;z)&=\int_{[0,1]^{2N}}e^{-2\pi i X\cdot t}
          (\mathcal Zf)(X,u;s+\tau t,z)\,ds\,dt .
\end{align*}
The sum is locally finite. Reindexing gives the two position
multipliers, and the increment $b$ in $s_j$ cancels $-bn_j$ in the
mark multiplier. Thus $\mathcal Zf$ is a section of $\mathcal L$.
The inverse extracts its zero mode after removing the displayed
exponential. At fixed marks Parseval gives a unitary extension with
squared metrics $H(y,z)=\exp(4\pi\operatorname{Im}y\cdot
\operatorname{Im}z/\operatorname{Im}\tau)$ and
$e^{4\pi t\cdot\operatorname{Im} X}H(u,z)$, using Lebesgue measure
on lifted positions and a period parallelogram on the compact side,
the same label measure, and unit cube measure in $s,t$. Indeed
the translated parallelograms tile the cover and the Fourier
coefficients recover the section on every tile. A marked exchange
on the source acts at $u-bn$ on the corresponding coefficient.
This norm identity concerns the Fourier pairing alone.

\subsubsection{The wave on the dynamical cover}
\label{rep:46-cover-transform}

Return to the scalar wave
$\Psi_u(x)=|\Delta(A)|^k F_{N,\omega}(A;hu)$ of
\eqref{eq:oval-four-interlacing-wave}, with $x=-hA$ reordered into
decreasing order. It is useful to justify evaluation of the ungauged
integral at collisions. At each transition from a row $A$ of length
$r$ take Dirichlet weights $(v_1,\ldots,v_r)$ with all parameters
$k$, and use as child the roots of
\[
 \sum_i v_i\prod_{\ell\ne i}(z-a_\ell).
\]
For distinct entries the $v_i$ are the residues of the ratio of
the child and parent polynomials. The Jacobian in the first $r-1$
weights is the absolute Cauchy determinant of
$-v_i/(a_i-b_j)$, equal to $|\Delta(B)/\Delta(A)|$. Substitution
gives $L_k(A,dB)$. The roots stay in the convex hull, since outside
it the reciprocals $(z-a_i)^{-1}$ lie in a common open half-plane.
On a small convex tube about a bounded interval the factor in
\eqref{eq:oval-four-branch-tilt} has a holomorphic logarithm for small
$|\omega|$. Inductively the integrand is symmetric holomorphic in
the child roots, hence holomorphic in the polynomial coefficients.
Compact domination on the simplex proves holomorphic extension in
$A$. At $A=(a,\ldots,a)$ it gives $\exp(-a\sum c_i)$. In particular
the normalization at the origin used in Theorem~\ref{rep:46-jet-integral}
holds through a multiple collision.

Set $L=2\pi i\tau$. For logarithmic rows $x^{(r)}$ let
$\ell_j=|x^{(N+1-j)}|-|x^{(N-j)}|$, using row sums and
$|x^{(0)}|=0$. Write $d\mu_{k,\omega}$ for the interlacing density
including the scalar gauge, so that
$\Psi_u=\int\exp(\sum u_j\ell_j)\,d\mu_{k,\omega}$. Introduce
\begin{equation}\label{rep:46-gaussian}
 (\mathcal T f)(u,\xi)=\sum_{n\in\mathbb Z^N}
   \omega^{\|n\|^2/2}e^{-2\pi i n\cdot\xi}f(u+bn).
\end{equation}
The winding variable now lives on the quotient by
$(\xi_j,u_j)\mapsto(\xi_j+1,u_j)$ and
$(\xi_j,u_j)\mapsto(\xi_j+\tau,u_j-b)$. In $(\xi_j,-u_j)$ this is
the cover of $S_b$ with the vertical periods omitted.

\begin{theorem}\label{rep:46-gaussian-inverse}
For holomorphic $f$ such that $\omega^{\|n\|^2/2}f(u+bn)$ decays
faster than every exponential in $\|n\|$ locally uniformly in $u$,
\eqref{rep:46-gaussian} identifies this space with holomorphic
sections of multipliers $1,e^{-L/2-2\pi i\xi_j}$ for the indicated
translations. Its inverse is integration over $[0,1]^N$ in $\xi$.
For $x_1>\cdots>x_N$ and $x_1-x_N<-\operatorname{Re}L$,
\[
 F=\mathcal T\Psi=\int\prod_j e^{u_j\ell_j}
 \vartheta_3\left(\xi_j-\frac{b\ell_j}{2\pi i}\,\middle|\,\tau\right)
                 d\mu_{k,\omega}.
\]
It satisfies the cleared pencil~\eqref{eq:oval-four-branch-pencil}
and the heat equation~\eqref{rep:46-heat} in the following form.
Put $D_{\xi_j}=-(2\pi i)^{-1}\partial_{\xi_j}$,
$W_j=u_j+bD_{\xi_j}$, $U^m f(u)=f(u+m)$,
$a(m)=\sum_j m_j(m_j-1)/2$, $|m|=\sum_j m_j$ and
$\mathsf H_x=\mathsf I_2(\omega)-\mathsf I_1(\omega)^2/2$. Then
\begin{align}
 d_{A,0}\sum_m(-z)^{|m|}\omega^{a(m)}
           \Delta(W+km)U^m F
   &=d_A(z)\sum_{|m|=0}\omega^{a(m)}
           \Delta(W+km)U^m F, \label{rep:46-cover-pencil}\\
 \left[\frac{\mathsf H_x}{h^2}+\frac12\sum_j W_j^2+
 b\left(\frac12\sum_j D_{\xi_j}^2-\partial_L\right)\right]F&=0.
 \label{rep:46-cover-heat}
\end{align}
\end{theorem}

\begin{proof}
Reindexing gives the second multiplier. Conversely the Fourier
coefficients for $e^{-2\pi i n\cdot\xi}$ obey
$f_n(u)=\omega^{n_j-1/2} f_{n-e_j}(u+be_j)$. Translation of the
integration circles in either imaginary direction gives the required
decay. This proves inversion. For $\Psi$ the row increments are
bounded, and the Gaussian dominates every linear exponential.
On compact subchambers the density has an integrable majorant by
the theta product in~\eqref{eq:oval-four-branch-tilt}. Expanding
$\vartheta_3$ thus gives the integral formula. On mode $n$, $W_j$
acts by $u_j+bn_j$. Multiply the original pencil by the label
Vandermonde before substituting these values. Differentiation of the
Gaussian contributes $\|n\|^2/2$ in the heat equation. The double
sums converge normally by the same bounds, so the identities near
$\omega=0$ continue throughout the stated domain. Under the second
translation, removal of the multiplier replaces $D_{\xi_j}$ by
$D_{\xi_j}+1$ and $\partial_L$ by
$\partial_L+D_{\xi_j}+1/2$. This verifies descent of both equations.
\end{proof}

\subsubsection{The Wronskian of the first-period continuations}

At $\omega=0$ the scalar integral itself supplies a basis of local
branches at generic labels. Write $n=N!$, $d_{ij}=u_i-u_j$ and
$\mathcal D=\{m\in\mathbb Z^N:0\le m_i<i\}$. For $m\in\mathcal D$
continue $\Psi_u|_{\omega=0}$ by $x\mapsto x+2\pi i m$ in the
chamber $\operatorname{Re}x_1>\cdots>\operatorname{Re}x_N$.
Denote the result by $f_m$ after dividing by
$h^{-k\binom N2}\prod_{j=2}^N\bigl(\Gamma(jk)/\Gamma(k)\bigr)$.

\begin{proposition}\label{rep:46-scalar-wronskian}
With rows and columns in the same order on $\mathcal D$,
\[
 \det(\partial_x^\alpha f_m)_{\alpha,m\in\mathcal D}
 =e^{(N-1)!(\sum_i x_i)(\sum_i u_i)}
 \prod_{i<j}\left[
 \frac{-2\pi i\,e^{\pi i(u_i+u_j)}}
      {\Gamma(k+d_{ij})\Gamma(k-d_{ij})}
 \right]^{n/2}.
\]
In particular the determinant is nonzero at a total label collision
for $k>0$.
\end{proposition}

\begin{proof}
In~\eqref{rep:46-matching} the highest derivatives are
$e_r(h\partial_x)$ and all potential terms lower their order by
at least two. Successive monic division shows that the monomials
indexed by $\mathcal D$ form a homogeneous basis over symmetric
polynomials. Reduce derivatives in that basis using the joint
equations. In the resulting first-order system a derivative raises
degree by one, so terms losing at least two orders never affect the
diagonal. Thus its $i$th trace is the free trace
$\sum_{\sigma\in S_N}u_{\sigma(i)}=(N-1)!\sum_j u_j$ by evaluation
at distinct roots. This gives the exponential factor.

The gauged regular solution of
Proposition~\ref{prop:rrs-hypergeometric-kernel} has the
Harish-Chandra expansion \cite{MirrorHO,LowOpdam}. In the indicated
normalization the coefficient at exponent $u$ is the product
in~\eqref{rep:cm-scalar-eq}. Indeed evaluating that product at
$\rho_i=k(N+1-2i)/2$ gives
$\prod_{j=2}^N\bigl(\Gamma(k)/\Gamma(jk)\bigr)$, and the change
from $A$ to $x$ supplies the power of $h$. With
$Z_j=e^{2\pi i u_j}$ the turn $m$ multiplies each branch by
$(Z^\sigma)^m$. Take the leading terms deep in the chamber for
generic $u$. The remaining determinants are monomial evaluations
at $u$ and $Z$. Each is its Vandermonde to the power $n/2$ with
the same sign, by grouping first by the last root and using the
ordinary Vandermonde determinant on that root and induction on the
remaining roots. Pair the opposite Gamma factors using
$\Gamma(d)\Gamma(-d)=-\pi/(d\sin\pi d)$. This gives the formula
and continuation gives the repeated-label values.
\end{proof}

The position period explains the shift by $b$. Let
$\Omega x=(x_2,\ldots,x_N,x_1+L)$, $Z_j=e^{2\pi i u_j}$ and
$P_j(T)=\prod_{\ell\ne j}(T-Z_\ell)/(Z_j-Z_\ell)$. Let
$\mathsf M_1,\mathsf M'_N$ be the first-period continuations in
the first slot of $x$ and the last slot of $\Omega x$, respectively.
On the branches of Theorem~\ref{rep:cm-rotation}, putting
$A_*=e^{\pi i k(N-1)}Y_1^b$, one has
\begin{align*}
 \Psi_u(\Omega x)&=A_*\sum_j \omega^{u_j}
            P_j(\mathsf M_1)\Psi_{u-be_j}(x),\\
 \Psi_u(x)&=A_*^{-1}\sum_j\omega^{-u_j-b}
            P_j(\mathsf M'_N)\Psi_{u+be_j}(\Omega x).
\end{align*}
Indeed dressing the expansion of
Proposition~\ref{rep:46-scalar-wronskian} by~\eqref{rep:46-Wkernel}
preserves the sum of Gamma-normalized branches. Group~\eqref{rep:cm-cyclic} by the new last label
$u_j$. Its preimage has first label $u_j-b$. The first turn selects
it using the Lagrange denominator at $e^{-2\pi i b}Z_j$.
For $d=u_j-u_\ell$ the ratio
$\sin\pi(d-b)/\sin\pi(d-b+k)$ is
$e^{\pi i k}(e^{-2\pi i b}Z_j-Z_\ell)/(Z_j-Z_\ell)$, giving the
first formula. For the reverse grouping the reciprocal sine ratio
is $e^{-\pi i k}(e^{2\pi i b}Z_j-Z_\ell)/(Z_j-Z_\ell)$.
Coincident values are taken in the combined expression by continuation.
Applying these identities mode by mode after multiplying by
$\Delta(Z)$ transports both directions through~\eqref{rep:46-gaussian}
without division at a resonance. In particular an individual position
turn generally changes the label divisor.

\subsubsection{The marked theta sections}

A scalar function of lifted labels need not have the residues required
by~\eqref{rep:46-order-A}. For example at $N=2$ and irrational real
$b$, apply that exchange to the constant function before
\eqref{rep:46-gaussian}. At $u_1-u_2=\tau+l-bm$, $l,m\in\mathbb Z$,
approaching transversally from a neighboring strip, the coefficient
of the simple pole is
\[
 \frac{e^{-2\pi i v}-e^{-2\pi i k}}{\Phi(v,k)}
 \sum_{n_1-n_2=m}\omega^{\|n\|^2/2}e^{-2\pi i n\cdot\xi}.
\]
Indeed multiplication by the transverse displacement bounds the
Kronecker functions uniformly by real periodicity, so the limit passes
through the sum. For generic $\xi,v$ these countably many coefficients
are nonzero. Their dense support on the wall precludes meromorphic
continuation. The same test applies generically to the interlacing
wave, since after removing its scalar gauge the value at total
collision is nonzero.

Instead take the unit-periodic multiplier
\[
 p_z(u)=\prod_{i<j}\vartheta(z_i-z_j+k)
       \prod_j\vartheta_3(u_j-z_j-\kappa_j\mid\tau).
\]
For symmetric $f$ the exact exchange is
$\mathcal A_i(v)(p_z f)=p_{s_i z} f$. Indeed after factoring out $f$
the poles cancel at all lifts by the marked multipliers. The two slot
lines have degree one, so their product section is unique up to scale.
At $d=-k$ the reflected term vanishes and the two products without the
odd prefactor agree. The scale $\Phi(-k,v)/\Phi(v,k)=
\vartheta(k-v)/\vartheta(k+v)$ gives precisely the stated prefactor.
The marked scalar wave is therefore $\mathcal T(p_z\Psi)$.

\begin{proposition}\label{rep:46-sharp-degree}
For $N\ge2$ let $L_1,\ldots,L_N$ be the slot lines of common
degree $D$ on $E$. If their classes are pairwise distinct,
products of sections span the full ordering fiber at every divisor
of degree $N$ when $D=N$. For $D<N$ they fail at a general reduced
divisor.
\end{proposition}

\begin{proof}
At degree $N$ restriction of each line $L_j$ to the divisor $U$ is
an isomorphism on sections unless $L_j=\mathcal O_E(U)$, since a
nontrivial degree-zero line has vanishing cohomology. Omit this
exceptional slot, or any one if none is exceptional. The ordering
scheme embeds as a closed subscheme of $U^{N-1}$ in the remaining
slots. Each slot satisfies the monic divisor equation and the missing
coordinate equals the Abel sum of $U$ minus the sum of the others,
also on infinitesimal points. Restriction of sections between finite
schemes is onto for a closed immersion. Multiply by a section of
the omitted line nonvanishing on the support, possible by basepoint
freeness.

For $0<D<N$ any $D$ evaluations in a slot are independent at a general
reduced $U=\sum[u_i]$ by the same degree-zero argument. In each slot
choose a relation $\sum_l a_{jl}s_j(u_l)=0$ with all coefficients
nonzero in chosen fiber frames. Such a choice exists since omitting
any evaluation still leaves a spanning set. Then
\[
 \sum_{\sigma}\operatorname{sgn}(\sigma)
   \prod_j a_{j,\sigma(j)}s_j(u_{\sigma(j)})
     =\det[a_{jl}s_j(u_l)]=0
\]
by the row sums. This gives a nonzero annihilator. For $D\le0$ the
dimension bound suffices.
\end{proof}

Take slot multipliers $1,e^{-\pi iN\tau-2\pi iN u_j+2\pi i(z_j+\kappa_j)}$
with the classes $z_j+\kappa_j$ pairwise distinct in $E$. The
preceding proposition gives local bases of products. The following
calculation shows where a fixed choice of columns must fail.

\begin{proposition}\label{rep:46-frame-divisor}
For $N\ge2$ fix an Abel fiber $\mathbb P^{N-1}$ of
$\operatorname{Sym}^N E$. Take degree-$N$ slot lines with pairwise
distinct classes. If $N!$ fixed products of slot sections are
independent at some point of this fiber, their evaluation
determinant vanishes on a divisor of degree $N\,N!/2$ there,
counted with multiplicity.
\end{proposition}
\begin{proof}
Use the ordered fiber and the finite map $\pi_A$ of
Proposition~\ref{rep:46-Abel-split}. The external product of the
same point line $\mathcal O_E([a])$ in every slot restricts to
$H=\pi_A^*\mathcal O(1)$. Indeed the hyperplane of divisors
containing $a$ pulls back to the sum of the slot divisors
$y_j=a$, as is also seen by evaluating the local monic polynomial
at $a$. Write the common degree-$N$ line as the line of a sum
of $N$ points. Its external product therefore restricts to
$H^{\otimes N}$. The remaining flat factors have the multipliers
of $\mathcal M_z$, up to constant lines. By the projection formula
and Proposition~\ref{rep:46-Abel-split}, the evaluation bundle is
\[
 \bigoplus_{r=1}^{N-1}
       \mathcal O(N-r)^{\,N a_{N-1,r-1}} .
\]
Reversing the order of a permutation of $N-1$ letters interchanges
$r-1$ descents with $N-r-1$ descents. Thus the multiplicities
of the twists $r$ and $N-r$ agree. Their total over all twists
is $N!$, so the determinant line is $\mathcal O(N\,N!/2)$.
The chosen sections give a nonzero section of this line.
\end{proof}

The degrees are $2,9,48$ for $N=2,3,4$.

\paragraph{Loss of rank away from collisions.}
For $N=3$ every choice of six products as in
Proposition~\ref{rep:46-frame-divisor} becomes dependent somewhere
with three distinct labels. Indeed, fix the Abel sum $a$. In the
fiber $\mathbb P^2$ the collision curve is the irreducible image of
\[
 E\longrightarrow\mathbb P^2,\qquad x\longmapsto 2[x]+[a-2x].
\]
A general divisor in the image has a unique double point, so the map
is generically one-to-one. The hyperplane of divisors containing a
general $y$ pulls back to $2[y]$ and the four simple solutions of
$2x=a-y$. The collision curve therefore has degree six. An effective
divisor supported on this curve has degree divisible by six, whereas
the determinant divisor has degree nine. Thus even on the open set
of distinct labels we must change the basis of products.

\paragraph{The transform in a local basis.}
Choose $N!$ products
$p_{z,a}$ forming a basis on one reference fiber of the ordering
map and transport them to permutations of the marks by the
checked exchanges. The positive line common to all slots is
symmetric, so residue cancellation and the braid and inverse laws
hold on this space. For symmetric functions $f_a$ in the domain of
Theorem~\ref{rep:46-gaussian-inverse},
\[
 (f_a)_a\longmapsto
       \mathcal T\Bigl(\sum_a p_{z,a}f_a\Bigr)
\]
is injective. Unit periodicity and real $b$ preserve the decay
condition. Take the constant Fourier coefficient and evaluate on
all orderings. The resulting matrix $P_z=(p_{z,a}(u^\sigma))_{\sigma a}$
is invertible on a dense open set by the choice of columns.
Recover the input there and continue the germs on the image,
using ordering jets at repeated points in compatible lifts.

The multipliers commute with the unit shifts in
\eqref{rep:46-cover-pencil}. For~\eqref{rep:46-cover-heat} the
connection on the ordering coefficients before the Gaussian
transform is given off the determinant divisor by
\[
 \nabla_L=\partial_L-(\partial_L P_z)P_z^{-1}.
\]
The matrix $P_z$ is injective as a map of locally free sheaves
since its determinant is generically nonzero. Its inverse on
the image sheaf recovers a unique germ $f$ from $P_z f$ even
along the divisor. There we define
$\nabla_L(P_z f)=P_z\partial_L f$. Pointwise inversion fails there.
The identity $\mathcal A_i P_z=P_{s_i z}$ gives covariance on the
image. To work on the entire evaluation bundle one changes local
bases as in Proposition~\ref{rep:46-sharp-degree} and transports the
connection matrix on each overlap. This gives no assertion of
regularity on the larger sheaf along the divisor. The $N!$ columns describe
orderings and give no spectral completeness statement.

\subsubsection{The ruled surface and the DELL theta basis}
\label{rep:46-theta-surface}

Penciak's Fourier-Mukai construction
\cite[Section~6.1]{Pen} gives a geometric interpretation of the
cover in Section~\ref{rep:46-cover-transform}. The transform of
the divisor $[0]+[\sigma]$ on the dual curve is the sum of two
flat lines for separate points. At coincidence use the length-two
scheme $\varepsilon^2=0$. For $b\ne0$ choose its coordinate so that
the inverse Poincar\'e multiplier is $1-b\varepsilon$. Then
\[
 (1-b\varepsilon)(1+u\varepsilon)=1+(u-b)\varepsilon .
\]
The resulting extension of $\mathcal O_E$ by itself is nonsplit.
A splitting would yield an entire function with increments $0,-b$
under $1,\tau$. Its derivative would be constant, which is
impossible. Thus the cover is the complement of the invariant
section in the projectivization of the Atiyah bundle $F_2$.
Quotienting further by $u\mapsto u+1$ gives the punctured flat line
with multiplier $e^{-2\pi i b}$ over $E$. In the coordinate
$r=e^{2\pi i u}$, the quotients by $(\xi,r)\mapsto(\xi,\omega r)$
and by $(\xi,r)\mapsto(\xi-Nb,\omega r)$ differ. The second gives
the spectral surface of Section~\ref{sec:dell-parabolic} at $\eta=b$.

For the comparison of theta spaces let $\omega=e^{2\pi i\tau_\omega}$
and allow the two moduli to vary independently with positive definite
imaginary part of the matrix with rows $(N\tau,-N\eta)$ and
$(-N\eta,\tau_\omega)$. Define
\[
 T_r(z,y)=\sum_{m\equiv r\pmod N}
 e^{\pi i\tau_\omega m^2/N+2\pi i m y}
                    \vartheta_3(z-m\eta\mid\tau),\qquad 0\le r<N .
\]
Their unit periods are trivial and
\begin{align*}
 T_r(z+\tau,y-\eta)&=e^{-\pi i\tau-2\pi iz}T_r(z,y),\\
 T_r(z-N\eta,y+\tau_\omega)&=
                  e^{-\pi iN\tau_\omega-2\pi iNy}T_r(z,y).
\end{align*}
The first law follows from the theta multiplier and the second
by replacing $m$ by $m+N$. Disjoint Fourier supports give a basis
of this $(1,N)$ theta space. More precisely, in the odd characteristic
$[1/2,1/2]$ the coefficients in~\eqref{eq:dell-support-fourier} are
\begin{equation}\label{rep:46-theta-comparison}
 F_r(z,y)=\omega^{r/2-r^2/(2N)}e^{\pi i\tau/4+\pi i(z+1/2)}
 T_r\left(z+\frac{\tau+1}{2},y+\frac{1-\tau_\omega-\eta}{2}\right).
\end{equation}
Indeed with $m=r+lN$ the exponent $lr+Nl(l-1)/2$ equals
$(m^2-r^2)/(2N)-(m-r)/2$. Completing the square in the odd
characteristic gives the remaining factor.

To see these same functions in the marked transform, return to
$\tau_\omega=\tau$ and $\eta=b$. In slot $j$ choose the level-$N$
section with Fourier exponents $m\equiv r_j\pmod N$ and coefficients
$\exp(\pi i\tau m^2/N-2\pi i m(z_j+\kappa_j)/N)$. Substitution into
\eqref{rep:46-gaussian} and summation over the winding, using
evenness of $\vartheta_3$, gives for a fixed array the factor
\[
 e^{u_j\ell_j}
 T_{r_j}\left(\xi_j-\frac{b\ell_j}{2\pi i},
                        u_j-\frac{z_j+\kappa_j}{N}\right).
\]
For $(\xi_j,u_j)\mapsto(\xi_j+\tau,u_j-b)$ the theta multiplier
cancels the extra factor of the leading exponential. The remaining
translations $u_j\mapsto u_j+1$ and
$(\xi_j,u_j)\mapsto(\xi_j-Nb,u_j+\tau)$ contribute, relative to
$\ell_j=0$, the factors $e^{\ell_j}$ and $e^{\tau\ell_j}$.
These vary across the array. For simultaneous translations they
cancel on the centered chart since $\sum_j\ell_j=\sum_i x_i$.

There is a precise particle interpretation of this variation.
For the spectral theta line $L$ the relative flat class is
$\phi_L(-b\ell_j/(2\pi i),0)$, since the exponential is a change of
frame on the universal cover. In the coordinates of
\eqref{eq:dell-surface-evaluation}, $\phi_M$ lifts to the identity
and the dual polarization satisfies $\phi_L\phi_M=[N]$. Hence
\[
 \delta_j=\left(-\frac{Nb\ell_j}{2\pi i},0\right),\qquad
 q_j=\frac{b\ell_j}{2\pi i},\quad P_j=1.
\]
For $b\ne0$ the independent complexified centered increments
therefore give a local Lagrangian immersion on the distinct locus at fixed
center.
Indeed their sum is the only linear constraint, and
$\sum_j dq_j\wedge d\log P_j$ restricts to zero. This calculation
does not identify that locus with a DELL Hamiltonian fiber.
For example, on the two-particle chart with $P_1=P_2=1$ and
$\omega=0$ the first Hamiltonian restricts to
\[
 \frac{\theta(d+\eta)+\theta(d-\eta)}{\theta(d)},
 \qquad d=q_1-q_2 .
\]
At $d=\tau$ the numerator is a nonzero multiple of
$(t^{-1}-t)\theta(\eta)$ for generic coupling. Thus even this
boundary Hamiltonian varies along the local slice.
Equation~\eqref{rep:46-theta-comparison} holds for independent
moduli. The wave comparison uses the indicated specialization.
A global identification of states still requires a pairing of the
varying flat lines, compatible with collisions and the parabolic
marking of Section~\ref{sec:dell-quot}.

%% file: sections/appendix-theta.tex
\section{Theta functions, principal parts and the elliptic Cauchy determinant}
\label{sec:amsreader-theta}
Two facts about an elliptic curve enter the oper construction. On a
nontrivial line bundle of degree zero, prescribed principal parts determine
a unique meromorphic section with no other poles. The Frobenius determinant
\eqref{eq:amsreader-frobenius} then evaluates the elliptic Cauchy minors
that occur in the Ruijsenaars matrices.
Let $\mathcal{E}=\mathbb C/(\mathbb Z+\tau\mathbb Z)$ with
$\operatorname{Im}\tau>0$. We use the odd Jacobi theta function with
periods in its argument normalized by
\[
 \vartheta(v+1)=-\vartheta(v),\qquad
 \vartheta(v+\tau)=-e^{-\pi i\tau-2\pi i v}\vartheta(v).
\]
Its zeros are simple and occur at lattice points. A common scalar in
$\vartheta$ cancels in the formulas below. In multiplicative notation
$\omega=e^{2\pi i\tau}$ and
$\theta_\omega(z)=\sum_{n\in\mathbb Z}\omega^{n(n-1)/2}(-z)^n$.
Reindexing gives $\theta_\omega(\omega z)=-z^{-1}\theta_\omega(z)$.
Thus a shift $v\mapsto v+\eta$ acts by multiplication by
$e^{2\pi i\eta}$ on $z=e^{2\pi iv}$. For the position theta in
Figure~\ref{amsframe:diamond}, Section~\ref{sec:two-body-edge-limits}
uses $\theta(z\mid p_{\rm fig})=\theta_{p_{\rm fig}^2}(z)$ in this Fourier
normalization.

\subsection*{Abel sums and principal parts}
Suppose a nonzero holomorphic theta section $Q$ has degree $d$ and
period laws $Q(v+1)=A Q(v)$, $Q(v+\tau)=B e^{-2\pi i d v}Q(v)$.
Integrating $Q'/Q$ around a period parallelogram shows that $Q$ has
$d$ zeros counted with multiplicity. For chosen lifts $s_1,\ldots,s_d$
of these zeros one has
\[
 Q(v)=c e^{\beta v}\prod_{b=1}^d\vartheta(v-s_b),\qquad
 A=(-1)^d e^\beta,\qquad
 B=(-1)^d e^{\beta\tau-\pi i d\tau+2\pi i\sum_b s_b}.
\]
Indeed the quotient by the theta product has no zeros or poles. Its
logarithmic derivative is holomorphic and doubly periodic and hence
constant. This proves the product formula and exhibits the Abel sum
in the second period law. Moving a lift by $\tau$ changes the
exponential frame accordingly. Equalities of sections in a fixed frame
therefore require both automorphies, in addition to equality of degrees.

Let $F$ be a nontrivial holomorphic line of degree zero on $\mathcal{E}$. A
nonzero holomorphic section would have no zeros and would trivialize
$F$. Thus $H^0(\mathcal{E},F)=0$. Since $K_{\mathcal{E}}$ is trivial, Serre duality gives
$H^1(\mathcal{E},F)=0$ as well. For any effective divisor $D$ the sequence
\[
 0\longrightarrow F\longrightarrow F(D)
   \longrightarrow F(D)|_D\longrightarrow0
\]
now identifies meromorphic sections with poles bounded by $D$ with
their principal parts at $D$. This gives both existence and uniqueness
in the nonresonant pole-matching argument for elliptic minors. When
$F=\mathcal O_{\mathcal{E}}$, the boundary map pairs those principal parts with
$dv$ by the sum of residues. Its vanishing gives existence, and a
constant may be added to a solution.

For example let $\mathcal{E}=\mathbb C^*/\omega^{\mathbb Z}$ and let a flat
line have multiplier $w$ under $z\mapsto\omega z$. It is
holomorphically trivial precisely when $w=\omega^m$ for some
$m\in\mathbb Z$. In that case $z^m$ provides a trivializing section.
Conversely a holomorphic nowhere-vanishing frame with this constant
multiplier has invariant logarithmic derivative $z f'(z)/f(z)$.
This descends to a holomorphic function on $\mathcal{E}$ and is constant, and
single-valuedness on $\mathbb C^*$ forces its value to be an integer.
This identifies the exceptional multipliers in the reconstruction
of the difference flag.

\subsection*{The Kronecker kernel}
For $[u]\ne0$ take the degree-zero line with multipliers
$(1,e^{-2\pi i u})$ in $v$. Its unique meromorphic section with a
single simple pole of residue one at $v=0$ is
\[
 \Phi(v,u)=\frac{\vartheta'(0)\vartheta(v+u)}
                  {\vartheta(v)\vartheta(u)} .
\]
The two theta period laws give its multipliers directly. The identical
formula with $u$ and $v$ interchanged describes its dependence on the
other elliptic coordinate. Near $v=0$ one has
$\Phi(v,u)=v^{-1}+\vartheta'(u)/\vartheta(u)+O(v)$.
Consequently $\Phi(v,u)\Phi(-v,u)$ is elliptic and even in $v$ and
has principal part $-v^{-2}$. Adding $\wp(v)$ removes its pole.
Evaluation at $v=-u$ fixes the constant, giving
\[
 \Phi(v,u)\Phi(-v,u)=\wp(u)-\wp(v).
\]
The identity extends meromorphically through coincident values. In
particular for diagonal momenta $(p,-p)$ and off-diagonals
$\nu\Phi(v,u),\nu\Phi(-v,u)$ the eCM characteristic polynomial is
$a^2-p^2-\nu^2(\wp(u)-\wp(v))$ in the holomorphic coupling convention.

\subsection*{The determinant and the Ruijsenaars signs}
For $x_i-y_j$ away from the lattice and $[u]\ne0$, the Frobenius
elliptic Cauchy identity \cite{KajiharaNoumi} in the present normalization reads
\begin{equation}
\begin{split}
 \det_{1\le i,j\le k}\Phi(x_i-y_j,u)
 &=\vartheta'(0)^k
   \frac{\vartheta(u+\sum_i(x_i-y_i))}{\vartheta(u)}
   \\[-2pt]
 &\hspace{6mm}\cdot\frac{\prod_{i<j}\vartheta(x_i-x_j)
                                  \vartheta(y_j-y_i)}
                            {\prod_{i,j}\vartheta(x_i-y_j)} .
\end{split}
\label{eq:amsreader-frobenius}
\end{equation}
To prove it, start with $k=1$, which is the kernel formula. As
functions of $x_k$ both sides have the same flat multipliers
$(1,e^{-2\pi i u})$. At $x_k=y_k$ the residue of the determinant is
the determinant with the last row and column removed. On the right
the factors involving a single index $k$ cancel in pairs, while the
simple pole of $1/\vartheta(x_k-y_k)$ cancels one $\vartheta'(0)$.
The residues agree by induction. Both expressions are alternating in
the $y_j$, so the residues at every $x_k=y_j$ agree with their
respective cofactor signs. Their difference is a holomorphic section
of the same nontrivial flat line and vanishes. Meromorphic continuation
gives the identity at all arguments for which the two sides are
defined.

For the ordinary eRS matrix put $x_i=z_i$, $y_i=z_i+\eta$ and
multiply each entry of the kernel by $\vartheta(-\eta)/\vartheta'(0)$.
For two particles, $v=z_1-z_2$, formula~\eqref{eq:amsreader-frobenius}
gives the determinant of this kernel matrix as
\[
 \frac{\vartheta(u-2\eta)}{\vartheta(u)}
 \frac{\vartheta(v)^2}{\vartheta(v-\eta)\vartheta(v+\eta)} .
\]
The column factors of the Lax matrix are
$Y_1\vartheta(v+\eta)/\vartheta(v)$ and
$Y_2\vartheta(v-\eta)/\vartheta(v)$. They cancel the last quotient,
leaving the coefficient $Y_1Y_2\vartheta(u-2\eta)/\vartheta(u)$
with positive sign in $\det(aI-L^R(u))$. In a principal minor of
higher rank this cancellation occurs for every pair of indices inside
the minor. The surviving factors have one particle inside the chosen
subset and the other outside, which gives the Ruijsenaars subset
Hamiltonians.

%% file: sections/appendix-apparency.tex
\section{Apparency of the one-point Fourier oper}
\label{app:apparency}
At positive integer coupling, the puncture of the one-point Fourier oper in
Section~\ref{sec:oval6} is apparent for every centered monic spectral
polynomial. Following \cite{StandaloneECM}, we deform a rational basis
of solutions and show that the obstruction to a logarithm-free basis
vanishes identically in the polynomial coefficients. Fix the elliptic modulus. For a centered monic polynomial $Y$ of degree $N$ let
\[
 D_{Y,m}=\theta^{-1}\sum_{j=0}^N\frac{(-m)^j}{j!}\theta^{(j)}Y^{(j)}(\partial).
\]
Passing from multiplicative Fourier theta to odd theta is accompanied by the corresponding exponential change of frame and recentering of $Y$. We call the puncture apparent when the local solutions of the normalized equation have trivial monodromy and admit meromorphic representatives there. Integral indicial roots alone allow logarithms. The calculation below addresses their possible coefficients.

\begin{proposition}
For $m\in\mathbb Z_{>0}$ the normalized equation has an apparent puncture at zero for every centered monic $Y$. Its vanishing orders in the gauge of $D_{Y,m}$ are $0,1,\ldots,N-2,Nm+N-1$.
\end{proposition}
\begin{proof}
First consider the rational limit, in which the theta function is replaced by $x$. Take distinct $\gamma_i$ with sum zero and $Y(w)=\prod_i(w-\gamma_i)$. Independent solutions of $[Y(\partial_x)-(m/x)Y'(\partial_x)]f=0$ are
\[
 f_i(x)=C_i\operatorname*{Res}_{w=\gamma_i}
          \frac{e^{wx}}{Y(w)^{m+1}}\,dw
       =e^{\gamma_i x}s_i(x),
\]
where $C_i$ makes $s_i$ monic of degree $m$. Indeed, applying $xY(\partial)-mY'(\partial)$ gives the residue of the derivative in $w$ of $e^{wx}/Y(w)^m$, which is zero. The exponential factors give independence. Abel's identity and the leading coefficient of the determinant give $\operatorname{Wr}(f_i)=\Delta(\gamma)x^{Nm}$ in the usual increasing jet order. The coefficient of $x^{Nm-1}$ in the Wronskian of any such monic tuple is minus the total sum of its polynomial roots times $\Delta(\gamma)$. The extra contribution from the differentiated monomials is a common translation derivative of the Vandermonde and hence vanishes.

Restrict to tuples with this total root sum zero. Requiring the Wronskian coefficients at powers $0,\ldots,Nm-2$ to vanish is a system of $Nm-1$ equations in $Nm-1$ coefficients. To check the Jacobian, work to first order at the displayed residue solution, with the $\gamma_i$ fixed. A variation in its kernel fixes the Wronskian and hence the subprincipal coefficient of the monic annihilator. The local holomorphic solution space has $N-1$ independent jets through order $N-2$: the distinct vanishing orders of a basis must run through the $N$ indicial roots, since all these solutions are holomorphic. These jets remain independent to first order. Solving their equations for the remaining coefficients shows that the only possible finite pole of each coefficient of the annihilator is simple, at zero. At infinity the constant polynomial in $\partial$ is $Y(\partial)$. The coefficient of $1/x$ is a polynomial $U(\partial)$ of degree at most $N-1$. Substitution of $e^{\gamma_i x}s_i(x)$ at its first subleading power gives $U(\gamma_i)=-mY'(\gamma_i)$, whence $U=-mY'$. This fixes the whole operator to first order. A nonzero variation of $s_i$ of degree $d<m$ would then give a solution of this same operator with leading uncancelled coefficient proportional to $(d-m)Y'(\gamma_i)$. It follows that all variations vanish. This proves invertibility.

Now set $z=tx$ and replace each factor $x-r$ in $s_i$ by $\sigma(t(x-r))/t$. The product is holomorphic in $t$ and the symmetric polynomial coefficients, also at a repeated root. Divide each resulting wave $e^{\gamma_i x}\prod_r\sigma(t(x-r))/t^m$ by $(\sigma(tx)/t)^m$. For fixed $t\ne0$ the Wronskian of the resulting waves is elliptic in $z$ because the lifted total root sum and the sum of the exponents are zero. Its only possible pole lies at zero. Multiplication by $(\sigma(tx)/t)^{Nm}$ clears the common denominator. Vanishing of the coefficients of the cleared Wronskian through $x^{Nm-2}$ gives holomorphic equations with the invertible rational Jacobian above. The implicit function theorem deforms the tuple; the coefficient that would give a simple pole then vanishes by the residue theorem. Thus the meromorphic Wronskian is a nonzero constant, and the first $N-1$ cleared jets remain independent.

For completeness, the Fourier covariance identifies the resulting annihilator. In the multiplicative theta frame multiply the monic equation of the cleared waves by $\theta$ on the left. Its coefficients are entire: the known subprincipal coefficient accounts for the Wronskian zero, and the $N-1$ independent jets give at most simple poles in the other coefficients before multiplication by $\theta$. Under $z\mapsto z+\tau$ the numerator operator acquires the theta multiplier and its differential symbol translates by $2\pi i m$. Thus, on expanding in the modes $(-1)^l\mathfrak q^{l(l-1)/2} e^{2\pi ilz}$, the $l$th polynomial is the zeroth one evaluated at $\partial-2\pi iml$. Its Taylor expansion recovers $D_{Y,m}$. The leading and subprincipal terms give the monic and centered normalizations in this frame. In the scaled variable the map from the $\gamma_i$ to the coefficients of the resulting polynomial approaches that for $\prod_i(w-\gamma_i)$, whose centered Jacobian is a Vandermonde. For every sufficiently small nonzero $t$ this provides an open set of centered polynomial coefficients at the original fixed modulus.

For $d\ge N-1$ the first possible coefficient on a monomial is
\[
 [x^{d-N+1}]\bigl(\theta D_{Y,m}x^d\bigr)
  =\theta'(0)\,d(d-1)\cdots(d-N+2)\bigl[d-(Nm+N-1)\bigr].
\]
Indeed only $\theta(x)\partial^N$ and
$-Nm\theta'(x)\partial^{N-1}$ can contribute. This exhibits the
resonant index and the independence of every earlier divisor from
the lower coefficients of $Y$.

In the theta gauge the first $N-1$ Taylor coefficients of a local solution can be assigned freely until the resonant compatibility at order $Nm+N-1$. The intervening recursion divides only by nonzero indicial values depending on $N,m$. The obstruction at the last index is therefore polynomial in the coefficients of $Y$ and linear in the prescribed jets. All these polynomials vanish on the open set just constructed, hence vanish identically. The last, larger-exponent solution follows from the ordinary Frobenius recursion. Dividing the resulting holomorphic basis by $\theta^m$ gives the meromorphic basis and shifts each exponent by $-m$, as asserted in Section~\ref{sec:oval6}.
\end{proof}

%% file: main.bbl
\begin{thebibliography}{BMMM}

\newcommand{\HistAMM}{%
\bibitem[AMM]{HistAMM} H.~Airault, H.~P.~McKean and J.~Moser,
\emph{Rational and elliptic solutions of the Korteweg--de Vries equation
and a related many-body problem},
Comm. Pure Appl. Math. \textbf{30} (1977), 95--148.
\href{https://doi.org/10.1002/cpa.3160300106}{Journal article}.}

\newcommand{\HistBaxter}{%
\bibitem[B1]{HistBaxter} R.~J.~Baxter,
\emph{Eight-vertex model in lattice statistics and one-dimensional anisotropic
Heisenberg chain. I. Some fundamental eigenvectors},
Ann. Physics \textbf{76} (1973), 1--24.
\href{https://doi.org/10.1016/0003-4916(73)90439-9}{Journal article}.}

\newcommand{\HistBethe}{%
\bibitem[B2]{HistBethe} H.~Bethe,
\emph{Zur Theorie der Metalle. I. Eigenwerte und Eigenfunktionen der linearen
Atomkette}, Z. Phys. \textbf{71} (1931), 205--226.
\href{https://doi.org/10.1007/BF01341708}{Journal article}.}

\newcommand{\HistBH}{%
\bibitem[BH]{HistBH} H.~W.~Braden and T.~J.~Hollowood,
\emph{The curve of compactified 6D gauge theories and integrable systems},
J. High Energy Phys. 12 (2003), 023.
\href{https://arxiv.org/abs/hep-th/0311024}{arXiv:hep-th/0311024}.}

\newcommand{\HistCal}{%
\bibitem[C1]{HistCal} F.~Calogero,
\emph{Solution of the one-dimensional $N$-body problems with quadratic
and/or inversely quadratic pair potentials},
J. Math. Phys. \textbf{12} (1971), 419--436.
\href{https://doi.org/10.1063/1.1665600}{Journal article}.}

\newcommand{\HistEK}{%
\bibitem[EK]{HistEK} P.~I.~Etingof and A.~A.~Kirillov, Jr.,
\emph{Representations of affine Lie algebras, parabolic differential
equations, and Lam\'e functions}, Duke Math. J. \textbf{74} (1994), 585--614.
\href{https://arxiv.org/abs/hep-th/9310083}{arXiv:hep-th/9310083}.}

\newcommand{\HistFelder}{%
\bibitem[F1]{HistFelder} G.~Felder, \emph{Elliptic quantum groups} (1994).
\href{https://arxiv.org/abs/hep-th/9412207}{arXiv:hep-th/9412207}.}

\newcommand{\HistFA}{%
\bibitem[FA]{HistFA} L.~Feh\'er and V.~Ayadi,
\emph{Trigonometric Sutherland systems and their Ruijsenaars duals from
symplectic reduction}, J. Math. Phys. \textbf{51} (2010), 103511.
\href{https://arxiv.org/abs/1005.4531}{arXiv:1005.4531}.}

\newcommand{\HistFFR}{%
\bibitem[FFR]{HistFFR} B.~Feigin, E.~Frenkel and N.~Reshetikhin,
\emph{Gaudin model, Bethe ansatz and critical level},
Comm. Math. Phys. \textbf{166} (1994), 27--62.
\href{https://arxiv.org/abs/hep-th/9402022}{arXiv:hep-th/9402022}.}

\newcommand{\HistFS}{%
\bibitem[FS]{HistFS} G.~Felder and A.~Schorr,
\emph{Separation of variables for quantum integrable systems on elliptic curves},
J. Phys. A \textbf{32} (1999), 8001--8022.
\href{https://arxiv.org/abs/math/9905072}{arXiv:math/9905072}.}

\newcommand{\HistGaudin}{%
\bibitem[G]{HistGaudin} M.~Gaudin, \emph{Diagonalisation d'une classe
d'hamiltoniens de spin}, J. Physique \textbf{37} (1976), 1087--1098.
\href{https://doi.org/10.1051/jphys:0197600370100108700}{Journal article}.}

\newcommand{\HistMoser}{%
\bibitem[M4]{HistMoser} J.~Moser, \emph{Three integrable Hamiltonian systems
connected with isospectral deformations}, Adv. Math. \textbf{16} (1975), 197--220.
\href{https://doi.org/10.1016/0001-8708(75)90151-6}{Journal article}.}

\newcommand{\HistRuijIII}{%
\bibitem[R3]{HistRuijIII} S.~N.~M.~Ruijsenaars,
\emph{Action-angle maps and scattering theory for some finite-dimensional
integrable systems. III. Sutherland type systems and their duals},
Publ. Res. Inst. Math. Sci. \textbf{31} (1995), 247--353.
\href{https://ems.press/journals/prims/articles/3771}{Journal article}.}

\newcommand{\HistRS}{%
\bibitem[RS]{HistRS} S.~N.~M.~Ruijsenaars and H.~Schneider,
\emph{A new class of integrable systems and its relation to solitons},
Ann. Physics \textbf{170} (1986), 370--405.
\href{https://doi.org/10.1016/0003-4916(86)90097-7}{Journal article}.}

\newcommand{\HistSuth}{%
\bibitem[S3]{HistSuth} B.~Sutherland,
\emph{Exact results for a quantum many-body problem in one dimension. II},
Phys. Rev. A \textbf{5} (1972), 1372--1376.
\href{https://doi.org/10.1103/PhysRevA.5.1372}{Journal article}.}

\newcommand{\HistWilson}{%
\bibitem[W]{HistWilson} G.~Wilson,
\emph{Collisions of Calogero--Moser particles and an adelic Grassmannian},
Invent. Math. \textbf{133} (1998), 1--41.
\href{https://doi.org/10.1007/s002220050237}{Journal article}.}

\newcommand{\HistYY}{%
\bibitem[YY]{HistYY} C.~N.~Yang and C.~P.~Yang,
\emph{One-dimensional chain of anisotropic spin-spin interactions. I.
Proof of Bethe's hypothesis for ground state in a finite system},
Phys. Rev. \textbf{150} (1966), 321--327.
\href{https://doi.org/10.1103/PhysRev.150.321}{Journal article}.}


\newcommand{\DiamondParBG}{%
\bibitem[BG]{BG} I.~Biswas and T.~L.~Gómez, \href{https://arxiv.org/abs/1908.08260}{\emph{Poisson structure on the moduli spaces of sheaves of pure dimension one on a surface}}.}

\newcommand{\DiamondParFog}{%
\bibitem[Fog]{Fog} J.~Fogarty, \href{https://doi.org/10.2307/2373541}{\emph{Algebraic Families on an Algebraic Surface}}, Amer. J. Math. 90 (1968), 511--521.}

\newcommand{\DiamondParHM}{%
\bibitem[HM]{HM} K.~Honigs and G.~McDonald,
\href{https://arxiv.org/abs/2307.13129}{\emph{Theta characteristics and the fixed locus of $[-1]$ on some varieties of Kummer type}}, Section 5.1, especially (5.1).}

\newcommand{\DiamondParMuk}{%
\bibitem[Muk2]{Muk} S.~Mukai, \emph{Symplectic structure of the moduli space of sheaves on an abelian or K3 surface}, Invent. Math. 77 (1984), 101--116.}

\newcommand{\DiamondParPen}{%
\bibitem[Pen1]{Pen} M.~Penciak, \href{https://arxiv.org/abs/1909.08107}{\emph{Spectral Description of the Spin Ruijsenaars-Schneider System}}.}

\newcommand{\DiamondParSWW}{%
\bibitem[SWW]{SWW} X.~Su, B.~Wang and X.~Wen, \href{https://arxiv.org/abs/1906.04475}{\emph{Parabolic Hitchin Maps and Their Generic Fibers}}.}

\newcommand{\DiamondParTalk}{%
\bibitem[Pen2]{Talk} M.~Penciak, \href{https://math.berkeley.edu/~pkoroteev/EISW2021Slides.pdf\#page=16}{\emph{Geometric Action-Angle Coordinates for the spin Ruijsenaars-Schneider system}}, Workshop on Elliptic Integrable Systems, March 9, 2021, final slide.}


\newcommand{\DiamondBibLowCheDunkl}{%
\bibitem[Ch1]{LowCheDunkl} I.~Cherednik,
\emph{A unification of Knizhnik-Zamolodchikov and Dunkl operators via affine Hecke algebras},
Invent. Math. \textbf{106} (1991), 411--431.}

\newcommand{\DiamondBibLowCheKZ}{%
\bibitem[Ch2]{LowCheKZ} I.~Cherednik,
\emph{Double affine Hecke algebras, Knizhnik-Zamolodchikov equations, and Macdonald's operators},
Int. Math. Res. Not. \textbf{1992}, no.~9, 171--180.}

\newcommand{\DiamondBibLowCheMac}{%
\bibitem[Ch3]{LowCheMac} I.~Cherednik,
\emph{Double affine Hecke algebras and Macdonald's conjectures},
Ann. of Math. (2) \textbf{141} (1995), 191--216.
\href{https://doi.org/10.2307/2118632}{doi:10.2307/2118632}.}

\newcommand{\DiamondBibLowCheNS}{%
\bibitem[Ch4]{LowCheNS} I.~Cherednik,
\emph{Nonsymmetric Macdonald polynomials},
Int. Math. Res. Not. \textbf{1995}, no.~10, 483--515.
\href{https://arxiv.org/abs/q-alg/9505029}{arXiv:q-alg/9505029}.}

\newcommand{\DiamondBibLowCheBook}{%
\bibitem[Ch5]{LowCheBook} I.~Cherednik,
\emph{Double Affine Hecke Algebras}, London Math. Soc. Lecture Note Ser.
\textbf{319}, Cambridge University Press, Cambridge, 2005.
\href{https://doi.org/10.1017/CBO9780511546501}{doi:10.1017/CBO9780511546501}.}

\newcommand{\DiamondBibLowEG}{%
\bibitem[EG]{LowEG} P.~Etingof and V.~Ginzburg,
\emph{Symplectic reflection algebras, Calogero-Moser space, and deformed Harish-Chandra homomorphism},
Invent. Math. \textbf{147} (2002), 243--348.
\href{https://arxiv.org/abs/math/0011114}{arXiv:math/0011114}.}

\newcommand{\DiamondBibLowEKR}{%
\bibitem[EKR]{LowEKR} P.~Etingof, D.~Kalinov and E.~Rains,
\emph{New realizations of deformed double current algebras and Deligne categories},
Transform. Groups \textbf{28} (2023), 185--239.
\href{https://arxiv.org/abs/2005.13604}{arXiv:2005.13604}.}

\newcommand{\DiamondBibLowGuay}{%
\bibitem[Gua]{LowGuay} N.~Guay,
\emph{Affine Yangians and deformed double current algebras in type A},
Adv. Math. \textbf{211} (2007), 436--484.
\href{https://doi.org/10.1016/j.aim.2006.08.007}{doi:10.1016/j.aim.2006.08.007}.}

\newcommand{\DiamondBibLowKir}{%
\bibitem[Kir]{LowKir} A.~A.~Kirillov, Jr.,
\emph{Lectures on affine Hecke algebras and Macdonald's conjectures},
Bull. Amer. Math. Soc. (N.S.) \textbf{34} (1997), 251--292.
\href{https://arxiv.org/abs/math/9501219}{arXiv:math/9501219}.}

\newcommand{\DiamondBibLowOpdam}{%
\bibitem[Op1]{LowOpdam} E.~M.~Opdam,
\emph{Harmonic analysis for certain representations of graded Hecke algebras},
Acta Math. \textbf{175} (1995), 75--121.
\href{https://doi.org/10.1007/BF02392487}{doi:10.1007/BF02392487}.}

\newcommand{\DiamondBibLowOpLectures}{%
\bibitem[Op2]{LowOpLectures} E.~M.~Opdam,
\emph{Lectures on Dunkl operators} (1998).
\href{https://arxiv.org/abs/math/9812007}{arXiv:math/9812007}.}

\newcommand{\DiamondBibLowSuzuki}{%
\bibitem[Suz1]{LowSuzuki} T.~Suzuki,
\emph{Rational and trigonometric degeneration of the double affine Hecke algebra of type $A$},
Int. Math. Res. Not. \textbf{2005}, no.~37, 2249--2262.
\href{https://arxiv.org/abs/math/0502534}{arXiv:math/0502534}.}

\newcommand{\DiamondBibLowLusztig}{%
\bibitem[Lu]{LowLusztig} G.~Lusztig, \emph{Affine Hecke algebras and their graded version},
J. Amer. Math. Soc. \textbf{2} (1989), no.~3.
\href{https://doi.org/10.1090/S0894-0347-1989-0991016-9}{doi:10.1090/S0894-0347-1989-0991016-9}.}

\newcommand{\DiamondBibLowVas}{%
\bibitem[Vas]{LowVas} E.~Vasserot,
\emph{Induced and simple modules of double affine Hecke algebras},
\href{https://arxiv.org/abs/math/0207127}{arXiv:math/0207127}.}

\newcommand{\DiamondBibLowVVSchur}{%
\bibitem[VV1]{LowVVSchur} M.~Varagnolo and E.~Vasserot,
\emph{From double affine Hecke algebras to quantized affine Schur algebras},
\href{https://arxiv.org/abs/math/0307047}{arXiv:math/0307047}.}

\newcommand{\DiamondBibLowVVFlag}{%
\bibitem[VV2]{LowVVFlag} M.~Varagnolo and E.~Vasserot,
\emph{Double affine Hecke algebras and affine flag manifolds, I},
\href{https://arxiv.org/abs/0911.5328}{arXiv:0911.5328}.}

\newcommand{\DiamondBibLowLiu}{%
\bibitem[Liu]{LowLiu} W.~Liu,
\emph{Knizhnik-Zamolodchikov functor for degenerate double affine Hecke algebras: algebraic theory},
Represent. Theory \textbf{26} (2022), 906--961.
\href{https://arxiv.org/abs/2011.10779}{arXiv:2011.10779}.}

\newcommand{\DiamondBibLowSuzukiCyl}{%
\bibitem[Suz2]{LowSuzukiCyl} T.~Suzuki,
\emph{Cylindrical Combinatorics and Representations of Cherednik Algebras of type A},
\href{https://arxiv.org/abs/math/0610029}{arXiv:math/0610029}.}

\newcommand{\DiamondBibLowGGOR}{%
\bibitem[GGOR]{LowGGOR} V.~Ginzburg, N.~Guay, E.~Opdam and R.~Rouquier,
\emph{On the category $\mathcal O$ for rational Cherednik algebras},
\href{https://arxiv.org/abs/math/0212036}{arXiv:math/0212036}.}

\newcommand{\DiamondBibLowGS}{%
\bibitem[GS]{LowGS} I.~Gordon and J.~T.~Stafford,
\emph{Rational Cherednik algebras and Hilbert schemes},
\href{https://arxiv.org/abs/math/0407516}{arXiv:math/0407516}.}


\newcommand{\DiamondBibCMParabolic}{%
\bibitem[BE]{RepCMParabolic} R.~Bezrukavnikov and P.~Etingof,
\emph{Parabolic induction and restriction functors for rational Cherednik algebras},
Selecta Math. (N.S.) \textbf{14} (2009), 397--425.
\href{https://arxiv.org/abs/0803.3639}{arXiv:0803.3639}.}

\newcommand{\DiamondBibCMRBFV}{%
\bibitem[BFV]{CMRBFV} V.~M.~Buchstaber, G.~Felder and A.~P.~Veselov,
\emph{Elliptic Dunkl operators, root systems, and functional equations},
Duke Math. J. \textbf{76} (1994), 885--911.
\href{https://arxiv.org/abs/hep-th/9403178}{arXiv:hep-th/9403178}.}

\newcommand{\DiamondBibCMRChKZ}{%
\bibitem[ChKZ]{CMRChKZ} I.~Cherednik,
\emph{Elliptic quantum many-body problem and double affine Knizhnik-Zamolodchikov equation} (1994).
\href{https://arxiv.org/abs/hep-th/9403136}{arXiv:hep-th/9403136}.}

\newcommand{\DiamondBibCMREM}{%
\bibitem[EM]{CMREM} P.~Etingof and X.~Ma,
\emph{On elliptic Dunkl operators},
Michigan Math. J. \textbf{57} (2008), 293--304.
\href{https://doi.org/10.1307/mmj/1220879410}{doi:10.1307/mmj/1220879410}.
\href{https://arxiv.org/abs/0706.2152}{arXiv:0706.2152}.}


\newcommand{\DiamondBibRepAFG}{%
\bibitem[AFG]{RepAFG} M.~Ando, C.~P.~French and N.~Ganter,
\emph{The Jacobi orientation and the two-variable elliptic genus},
\href{https://arxiv.org/abs/math/0605554}{arXiv:math/0605554}.}

\newcommand{\DiamondBibRepAGP}{%
\bibitem[AGP]{RepAGP} D.~Anderson, R.~Gonzales and S.~Payne,
\emph{Equivariant Grothendieck-Riemann-Roch and localization in operational K-theory},
\href{https://arxiv.org/abs/1907.00076}{arXiv:1907.00076}.}

\newcommand{\DiamondBibRepAP}{%
\bibitem[AP]{RepAP} D.~Anderson and S.~Payne, \emph{Operational K-theory},
\href{https://arxiv.org/abs/1301.0425}{arXiv:1301.0425}.}

\newcommand{\DiamondBibRepBEHT}{%
\bibitem[BEHT]{RepBEHT} F.~Benini, R.~Eager, K.~Hori and Y.~Tachikawa, \emph{Elliptic genera of 2d $\mathcal N=2$ gauge theories}, \href{https://arxiv.org/abs/1308.4896}{arXiv:1308.4896}.}

\newcommand{\DiamondBibRepB}{%
\bibitem[Bou]{RepB} J.-E.~Bourgine, \emph{Fiber-base duality from the algebraic perspective}, \href{https://arxiv.org/abs/1810.00301}{arXiv:1810.00301}.}

\newcommand{\DiamondBibRepCK}{%
\bibitem[CK]{RepCK} P.~Cheewaphutthisakun and H.~Kanno, \emph{Quasi-Hopf twist and elliptic Nekrasov factor}, \href{https://arxiv.org/abs/2110.03970}{arXiv:2110.03970}.}

\newcommand{\DiamondBibRepFJMM}{%
\bibitem[FJMM]{RepFJMM} B.~Feigin, M.~Jimbo, T.~Miwa and E.~Mukhin,
\emph{Quantum toroidal $\mathfrak{gl}_1$ and Bethe ansatz}, \href{https://arxiv.org/abs/1502.07194}{arXiv:1502.07194}.}

\newcommand{\DiamondBibRepGK}{%
\bibitem[GaKi]{RepGK} N.~Garner and O.~Kivinen,
\emph{Generalized affine Springer theory and Hilbert schemes on planar curves},
\href{https://arxiv.org/abs/2004.15024}{arXiv:2004.15024}.}

\newcommand{\DiamondBibRepKO}{%
\bibitem[KO]{RepKO} H.~Konno and K.~Oshima,
\emph{Elliptic Quantum Toroidal Algebra $U_{q,t,p}(gl_{1,tor})$ and Affine Quiver Gauge Theories},
\href{https://arxiv.org/abs/2112.09885}{arXiv:2112.09885}.}

\newcommand{\DiamondBibRepMi}{%
\bibitem[Mi]{RepMi} K.~Miki, \emph{A $(q,\gamma)$ analog of the $W_{1+\infty}$ algebra}, J.~Math.~Phys.~\textbf{48} (2007), \href{https://doi.org/10.1063/1.2823979}{123520}.}

\newcommand{\DiamondBibRepMu}{%
\bibitem[Muk]{RepMu} S.~Mukai, \emph{Duality between $D(X)$ and $D(\widehat X)$
with its application to Picard sheaves}, Nagoya Math.~J.
\textbf{81} (1981), 153--175. See also C.~Schnell,
\emph{The Fourier-Mukai transform made easy}, \href{https://arxiv.org/abs/1905.13287}{arXiv:1905.13287}.}

\newcommand{\DiamondBibRepN}{%
\bibitem[N5]{RepN} A.~Negu\c{t}, \emph{Rational, trigonometric, elliptic algebras and moduli spaces of sheaves on surfaces}, \href{https://arxiv.org/abs/2407.00522}{arXiv:2407.00522}.}

\newcommand{\DiamondBibRepNSS}{%
\bibitem[NSS]{RepNSS} A.~Negu\c{t}, F.~Sala and O.~Schiffmann,
\emph{Shuffle algebras for quivers as quantum groups},
\href{https://arxiv.org/abs/2111.00249}{arXiv:2111.00249}.}

\newcommand{\DiamondBibRepO}{%
\bibitem[Oku]{RepO} A.~Okounkov, \emph{A remark on Fourier pairing and
binomial formula for Macdonald polynomials}, \href{https://arxiv.org/abs/math/0110269}{arXiv:math/0110269}.
Theorems 2 and 3.}

\newcommand{\DiamondBibRepPol}{%
\bibitem[Pol]{RepPol} A.~Polishchuk,
\emph{Analogue of Weil representation for abelian schemes},
\href{https://arxiv.org/abs/alg-geom/9712021}{arXiv:alg-geom/9712021}.}

\newcommand{\DiamondBibRepR}{%
\bibitem[Rai]{RepR} E.~M.~Rains, \emph{Elliptic Double Affine Hecke Algebras},
\href{https://arxiv.org/abs/1709.02989}{arXiv:1709.02989}.}

\newcommand{\DiamondBibRepS}{%
\bibitem[Sch]{RepS} O.~Schiffmann, \emph{Drinfeld realization of the elliptic Hall algebra},
\href{https://arxiv.org/abs/1004.2575}{arXiv:1004.2575}.}

\newcommand{\DiamondBibRepSV}{%
\bibitem[SV3]{RepSV} O.~Schiffmann and E.~Vasserot, \emph{The elliptic Hall algebra and the equivariant $K$-theory of the Hilbert scheme of $\mathbb A^2$}, \href{https://arxiv.org/abs/0905.2555}{arXiv:0905.2555}.}

\newcommand{\DiamondBibRepZZ}{%
\bibitem[ZZ]{RepZZ} G.~Zhao and C.~Zhong, \emph{A Langlands duality of
elliptic Hecke algebras}, \href{https://arxiv.org/abs/2310.13460}{arXiv:2310.13460}.}

\newcommand{\DiamondBibRepDI}{%
\bibitem[DI]{RepDI} J.~Ding and K.~Iohara,
\emph{Generalization and Deformation of Drinfeld quantum affine algebras},
\href{https://arxiv.org/abs/q-alg/9608002}{arXiv:q-alg/9608002}.}

\newcommand{\DiamondBibRepGKV}{%
\bibitem[GKV]{RepGKV} V.~Ginzburg, M.~Kapranov and E.~Vasserot,
\emph{Residue construction of Hecke algebras},
\href{https://arxiv.org/abs/alg-geom/9512017}{arXiv:alg-geom/9512017}.}

\newcommand{\DiamondBibRepAr}{%
\bibitem[Ar]{RepAr} D.~Arinkin, \emph{Duality for representations of 1-motives},
Appendix A to R.~Donagi and T.~Pantev, \emph{Torus fibrations, gerbes, and duality},
\href{https://arxiv.org/abs/math/0306213}{arXiv:math/0306213}.}

\newcommand{\DiamondBibRepBS}{%
\bibitem[BS]{RepBS} D.~Bergh and O.~M.~Schn\"urer,
\emph{Decompositions of derived categories of gerbes and of families of Brauer-Severi varieties},
\href{https://arxiv.org/abs/1901.08945}{arXiv:1901.08945}.}

\newcommand{\DiamondBibRepCH}{%
\bibitem[CaH]{RepCH} J.~Campbell and A.~Hayash,
\emph{Geometric class field theory and Cartier duality},
\href{https://arxiv.org/abs/1710.02892}{arXiv:1710.02892}.}

\newcommand{\DiamondBibRepZhu}{%
\bibitem[Zhu]{RepZhu} X.~Zhu,
\emph{An introduction to affine Grassmannians and the geometric Satake equivalence},
\href{https://arxiv.org/abs/1603.05593}{arXiv:1603.05593}.}


\bibitem[ABMMZ]{DELLSWTheta} G.~Aminov, H.~W.~Braden, A.~Mironov, A.~Morozov and A.~Zotov,
\emph{Seiberg--Witten curves and double-elliptic integrable systems},
J. High Energy Phys. 01 (2015), 033.
\href{https://arxiv.org/abs/1410.0698}{arXiv:1410.0698}.

\bibitem[ABR]{RepABR} R.~M.~Adin, F.~Brenti and Y.~Roichman,
\emph{Descent Representations and Multivariate Statistics},
\href{https://arxiv.org/abs/math/0112073}{arXiv:math/0112073}.

\DiamondBibRepAFG

\DiamondBibRepAGP

\bibitem[AHK$^{+}$1]{QEllAH2} H.~Awata, K.~Hasegawa, H.~Kanno, R.~Ohkawa, S.~Shakirov, J.~Shiraishi and Y.~Yamada, \emph{Non-stationary difference equation and affine Laumon space II: Quantum Knizhnik--Zamolodchikov equation}, SIGMA \textbf{20} (2024), 077. \href{https://arxiv.org/abs/2309.15364}{arXiv:2309.15364}.

\bibitem[AHK$^{+}$2]{QEllAH3} H.~Awata, K.~Hasegawa, H.~Kanno, R.~Ohkawa, S.~Shakirov, J.~Shiraishi and Y.~Yamada, \emph{Non-stationary difference equation and affine Laumon space III: Generalization to $\widehat{\mathfrak{gl}_N}$}, SIGMA \textbf{22} (2026), 115. \href{https://arxiv.org/abs/2510.27142}{arXiv:2510.27142}.

\bibitem[AKKS]{WilsonAKKS} P.~Agarwal, J.~Kim, S.~Kim and A.~Sciarappa,
\emph{Wilson surfaces in M5-branes}, J. High Energy Phys. 08 (2018), 119.
\href{https://arxiv.org/abs/1804.09932}{arXiv:1804.09932}.

\bibitem[AKMM]{LaumonELS} H.~Awata, H.~Kanno, A.~Mironov and A.~Morozov,
\emph{Elliptic lift of the Shiraishi function as a non-stationary double-elliptic function}, J. High Energy Phys. 08 (2020), 150.
\href{https://arxiv.org/abs/2005.10563}{arXiv:2005.10563}.

\bibitem[AL]{MirrorAtaiLangmann} F.~Atai and E.~Langmann,
\emph{Exact solutions by integrals of the non-stationary elliptic Calogero-Sutherland equation},
J. Integrable Syst. \textbf{5} (2020), xyaa001.
\href{https://arxiv.org/abs/1908.00529}{arXiv:1908.00529}.

\HistAMM

\bibitem[AO]{IntroAO} M.~Aganagic and A.~Okounkov,
\emph{Elliptic stable envelopes}, J. Amer. Math. Soc. \textbf{34} (2021), 79--133.
\href{https://arxiv.org/abs/1604.00423}{arXiv:1604.00423}.

\DiamondBibRepAP

\DiamondBibRepAr

\bibitem[ArSh]{LaumonAS} S.~Arthamonov and Sh.~Shakirov,
\emph{An elliptic generalization of $A_1$ spherical DAHA at $K=2$},
Int. Math. Res. Not. IMRN (2024), no.~19, 13046--13084.
\href{https://arxiv.org/abs/2306.00215}{arXiv:2306.00215}.

\bibitem[AS]{Oval7AS} N.~Arbesfeld and O.~Schiffmann,
\emph{A presentation of the deformed $W_{1+\infty}$ algebra},
in \emph{Symmetries, Integrable Systems and Representations},
Springer Proc. Math. Stat. \textbf{40} (2013), 1--13.
\href{https://arxiv.org/abs/1209.0429}{arXiv:1209.0429}.

\HistBaxter

\HistBethe

\bibitem[B3]{BilleyRS} E.~Billey,
\emph{Algebraic nested Bethe ansatz for the elliptic Ruijsenaars model}, preprint (1998).
\href{https://arxiv.org/abs/math/9806068}{arXiv:math/9806068}.

\bibitem[BB]{RepCMBanica} T.~Banica and J.~Bichon,
\emph{Hopf images and inner faithful representations}.
\href{https://arxiv.org/abs/0807.3827}{arXiv:0807.3827}.

\bibitem[BBS]{RepCMBBS} H.~W.~Braden and J.~G.~B.~Byatt-Smith,
\emph{On a Functional Differential Equation of Determinantal Type}.
\href{https://arxiv.org/abs/math/9804082}{arXiv:math/9804082}.

\bibitem[BD]{IntroBD}
A.~Beilinson and V.~Drinfeld, \emph{Opers} (2005).
\href{https://arxiv.org/abs/math/0501398}{arXiv:math/0501398}.

\bibitem[BDH]{IntroBDHitchin}
A.~Beilinson and V.~Drinfeld, \emph{Quantization of Hitchin's integrable system and Hecke eigensheaves}, preprint.
\href{https://math.uchicago.edu/~drinfeld/langlands/QuantizationHitchin.pdf}{Authors' manuscript}.

\bibitem[Be]{BeauvilleHilbert} A.~Beauville,
\emph{Vari\'et\'es k\"ahl\'eriennes dont la premi\`ere classe de Chern est nulle},
J. Differential Geom. \textbf{18} (1983), 755--782.
\href{https://doi.org/10.4310/jdg/1214438181}{doi:10.4310/jdg/1214438181}.

\DiamondBibCMParabolic

\DiamondBibRepBEHT

\bibitem[BF]{LaumonBF} A.~Braverman and M.~Finkelberg,
\emph{Finite difference quantum Toda lattice via equivariant $K$-theory}, Transform. Groups \textbf{10} (2005), 363--386.
\href{https://arxiv.org/abs/math/0503456}{arXiv:math/0503456}.

\DiamondBibCMRBFV

\DiamondParBG

\bibitem[BGOR]{IntroBGOR}
H.~W.~Braden, A.~Gorsky, A.~Odesskii and V.~Rubtsov, \emph{Double elliptic dynamical systems from generalized Mukai--Sklyanin algebras}, Nuclear Phys. B \textbf{633} (2002), 414--442.
\href{https://arxiv.org/abs/hep-th/0111066}{arXiv:hep-th/0111066}.

\HistBH

\bibitem[BKK]{QEllBKK} M.~Bullimore, H.-C.~Kim and P.~Koroteev, \emph{Defects and quantum Seiberg--Witten geometry}, J. High Energy Phys. 05 (2015), 095. \href{https://arxiv.org/abs/1412.6081}{arXiv:1412.6081}.

\bibitem[BMMM]{DualCMBMMM} H.~W.~Braden, A.~Marshakov, A.~Mironov and A.~Morozov,
\emph{On double-elliptic integrable systems. I. A duality argument for the case of $SU(2)$},
Nucl. Phys. B \textbf{573} (2000), 553--572.
\href{https://arxiv.org/abs/hep-th/9906240}{arXiv:hep-th/9906240}.

\bibitem[BoD]{MirrorBottaDinkins} T.~M.~Botta and H.~Dinkins,
\emph{Vertex functions for bow varieties and their mirror symmetry} (2025).
\href{https://arxiv.org/abs/2507.13219}{arXiv:2507.13219}.

\DiamondBibRepB

\bibitem[Bry]{BrylawskiDominance} T.~Brylawski,
\emph{The lattice of integer partitions}, Discrete Math. \textbf{6} (1973),
201--219. \href{https://doi.org/10.1016/0012-365X(73)90094-0}{doi:10.1016/0012-365X(73)90094-0}.

\DiamondBibRepBS

\HistCal

\bibitem[C2]{Ch} O.~Chalykh, \emph{Quantum Lax pairs via Dunkl and Cherednik operators}, Comm. Math. Phys. 369 (2019), 261--316. \href{https://arxiv.org/abs/1804.01766}{arXiv:1804.01766}.

\bibitem[C3]{ChalykhBispectral} O.~A.~Chalykh,
\emph{Bispectrality for the quantum Ruijsenaars model and its integrable deformation},
J. Math. Phys. \textbf{41} (2000), 5139--5167.
\href{https://doi.org/10.1063/1.533399}{doi:10.1063/1.533399}.

\bibitem[C4]{ChalykhMac} O.~Chalykh,
\emph{Macdonald polynomials and algebraic integrability},
Adv. Math. \textbf{166} (2002), 193--259.
\href{https://arxiv.org/abs/math/0212313}{arXiv:math/0212313}.

\bibitem[CEO]{GeneralLame} O.~Chalykh, P.~Etingof and A.~Oblomkov,
\emph{Generalized Lam\'e operators},
Comm. Math. Phys. \textbf{239} (2003), 115--153.
\href{https://arxiv.org/abs/math/0212029}{arXiv:math/0212029}.

\DiamondBibRepCH

\DiamondBibLowCheDunkl

\DiamondBibLowCheKZ

\DiamondBibLowCheMac

\DiamondBibLowCheNS

\DiamondBibLowCheBook

\bibitem[Che]{MirrorCherednik} I.~Cherednik,
\emph{Macdonald's evaluation conjectures and difference Fourier transform},
Invent. Math. \textbf{122} (1995), 119--145.
\href{https://arxiv.org/abs/q-alg/9412016}{arXiv:q-alg/9412016}.

\DiamondBibCMRChKZ

\DiamondBibRepCK

\bibitem[D]{QLowDunkl} C.~F.~Dunkl,
\emph{Differential-difference operators associated to reflection groups},
Trans. Amer. Math. Soc. \textbf{311} (1989), 167--183.
\href{https://doi.org/10.1090/S0002-9947-1989-0951883-8}{Journal article}.

\bibitem[DG]{MirrorDG} J.~J.~Duistermaat and F.~A.~Gr\"unbaum,
\emph{Differential equations in the spectral parameter},
Comm. Math. Phys. \textbf{103} (1986), 177--240.
\href{https://doi.org/10.1007/BF01206937}{Journal article}.

\DiamondBibRepDI

\bibitem[Din]{MirrorDinkins} H.~Dinkins,
\emph{3d mirror symmetry of the cotangent bundle of the full flag variety} (2020).
\href{https://arxiv.org/abs/2011.08603}{arXiv:2011.08603}.

\bibitem[DK]{LaumonToda} P.~Di Francesco and R.~Kedem,
\emph{The non-stationary $\widehat{\mathfrak{gl}}_N$ affine Laumon function and its difference equation}, preprint (2026).
\href{https://arxiv.org/abs/2611.17719}{arXiv:2611.17719}.

\bibitem[DLMF]{CMRDLMF} NIST Digital Library of Mathematical Functions,
\emph{Hypergeometric Function}, Chapter~15, \S15.8,
\href{https://dlmf.nist.gov/15.8.E2}{formula (15.8.2)}.

\bibitem[E]{DualCMEtingof} P.~Etingof,
\emph{Cherednik and Hecke algebras of varieties with a finite group action},
Mosc. Math. J. \textbf{17} (2017), 635--666.
\href{https://arxiv.org/abs/math/0406499}{arXiv:math/0406499}.

\bibitem[EFMV]{DualCMEFMV} P.~Etingof, G.~Felder, X.~Ma and A.~Veselov,
\emph{On elliptic Calogero--Moser systems for complex crystallographic reflection groups},
J. Algebra \textbf{329} (2011), 107--129.
\href{https://arxiv.org/abs/1003.4689}{arXiv:1003.4689}.

\DiamondBibLowEG

\HistEK

\DiamondBibLowEKR

\DiamondBibCMREM

\bibitem[ER]{DellER} B.~Enriquez and V.~Rubtsov,
\emph{Commuting families in skew fields and quantization of Beauville's fibration},
Duke Math. J. \textbf{119} (2003), 197--219.
\href{https://arxiv.org/abs/math/0112276}{arXiv:math/0112276}.

\bibitem[ESV]{MirrorESVTrace} P.~Etingof, O.~Schiffmann and A.~Varchenko,
\emph{Traces of intertwiners for quantum groups and difference equations, II} (2002).
\href{https://arxiv.org/abs/math/0207157}{arXiv:math/0207157}.

\HistFelder

\bibitem[F2]{IntroFrenkel}
E.~Frenkel, \emph{Opers on the projective line, flag manifolds and Bethe Ansatz}, Mosc. Math. J. \textbf{4} (2004), 655--705.
\href{https://arxiv.org/abs/math/0308269}{arXiv:math/0308269}.

\HistFA

\bibitem[FFNR]{LaumonYangian} B.~Feigin, M.~Finkelberg, A.~Negu\c{t} and L.~Rybnikov,
\emph{Yangians and cohomology rings of Laumon spaces}.
\href{https://arxiv.org/abs/0812.4656}{arXiv:0812.4656}.

\HistFFR

\bibitem[FGNR]{MirrorFGNR} V.~Fock, A.~Gorsky, N.~Nekrasov and V.~Rubtsov,
\emph{Duality in integrable systems and gauge theories},
J. High Energy Phys. 07 (2000), 028.
\href{https://arxiv.org/abs/hep-th/9906235}{arXiv:hep-th/9906235}.

\bibitem[FHK]{WilsonFHK} B.~Filoche, S.~Hohenegger and T.~Kimura,
\emph{Surface defects in $A$-type little string theories}.
\href{https://arxiv.org/abs/2412.15048}{arXiv:2412.15048}.

\bibitem[FJ]{FeiginJohnston} M.~Feigin and D.~Johnston,
\emph{A class of Baker--Akhiezer arrangements},
Comm. Math. Phys. \textbf{328} (2014), 1117--1157.
\href{https://arxiv.org/abs/1212.3597}{arXiv:1212.3597}.

\bibitem[FHHSY]{RepFHH} B.~Feigin, K.~Hashizume, A.~Hoshino, J.~Shiraishi and S.~Yanagida,
\emph{A commutative algebra on degenerate $\mathbb{CP}^1$ and Macdonald polynomials},
\href{https://arxiv.org/abs/0904.2291}{arXiv:0904.2291}.

\DiamondBibRepFJMM
\bibitem[FJMM2]{RepFJMMFinite} B.~Feigin, M.~Jimbo, T.~Miwa and E.~Mukhin,
\emph{Finite type modules and Bethe Ansatz for quantum toroidal $\mathfrak{gl}_1$},
\href{https://arxiv.org/abs/1603.02765}{arXiv:1603.02765}.

\bibitem[FKSZ]{IntroFKSZ}
E.~Frenkel, P.~Koroteev, D.~S.~Sage and A.~M.~Zeitlin, \emph{$q$-opers, $QQ$-systems, and Bethe Ansatz}, J. Eur. Math. Soc. \textbf{26} (2024), 355--405.
\href{https://arxiv.org/abs/2002.07344}{arXiv:2002.07344}.

\DiamondParFog

\bibitem[FOS]{LaumonDIM} M.~Fukuda, Y.~Ohkubo and J.~Shiraishi,
\emph{Non-stationary Ruijsenaars functions for $\kappa=t^{-1/N}$ and intertwining operators of Ding--Iohara--Miki algebra}, SIGMA \textbf{16} (2020), 116.
\href{https://arxiv.org/abs/2002.00243}{arXiv:2002.00243}.

\bibitem[FR]{RepCMFR} G.~Felder and M.~Ren,
\emph{Quantum Groups for Restricted SOS Models}.
\href{https://arxiv.org/abs/2010.01060}{arXiv:2010.01060}.

\bibitem[FRV]{LaumonFRV} G.~Felder, R.~Rim\'anyi and A.~Varchenko,
\emph{Elliptic dynamical quantum groups and equivariant elliptic cohomology},
SIGMA \textbf{14} (2018), 132.
\href{https://arxiv.org/abs/1702.08060}{arXiv:1702.08060}.

\HistFS

\bibitem[Fu]{FultonIntersection} W.~Fulton, \emph{Intersection theory},
second ed., Ergebnisse der Mathematik und ihrer Grenzgebiete (3),
vol.~2, Springer, Berlin, 1998.
\href{https://doi.org/10.1007/978-1-4612-1700-8_15}{Chapter~14}.

\bibitem[FV1]{FVKZBCurve} G.~Felder and A.~Varchenko, \emph{Integral representation of solutions of the elliptic Knizhnik--Zamolodchikov--Bernard equations}. \href{https://arxiv.org/abs/hep-th/9502165}{arXiv:hep-th/9502165}.

\bibitem[FV2]{FVB} G.~Felder and A.~Varchenko, \emph{Algebraic Bethe ansatz for the elliptic quantum group $E_{\tau,\eta}(sl_2)$}. \href{https://arxiv.org/abs/q-alg/9605024}{arXiv:q-alg/9605024}.

\bibitem[FV3]{CMRFVR} G.~Felder and A.~Varchenko,
\emph{Elliptic quantum groups and Ruijsenaars models} (1997).
\href{https://arxiv.org/abs/q-alg/9704005}{arXiv:q-alg/9704005}.

\bibitem[FV5]{FVIntegerLame} G.~Felder and A.~Varchenko,
\emph{Algebraic integrability of the two-body Ruijsenaars operator},
Funct. Anal. Appl. \textbf{32} (1998), 81--92.
\href{https://arxiv.org/abs/q-alg/9610024}{arXiv:q-alg/9610024}.

\HistGaudin

\DiamondBibRepGK

\bibitem[GGG]{GGGSeparated} S.~Ganguli, O.~J.~Ganor and J.~A.~Gill,
\emph{Twisted six dimensional gauge theories on tori, matrix models, and integrable systems},
J. High Energy Phys. 09 (2004), 014.
\href{https://arxiv.org/abs/hep-th/0311042}{arXiv:hep-th/0311042}.

\DiamondBibLowGGOR

\bibitem[GK]{IntroGK} D.~Gaiotto and P.~Koroteev,
\emph{On three dimensional quiver gauge theories and integrability},
J. High Energy Phys. 05 (2013), 126.
\href{https://arxiv.org/abs/1304.0779}{arXiv:1304.0779}.

\bibitem[GKKS]{QUpInoz} A.~Gorsky, P.~Koroteev, O.~Koroteeva and S.~Shakirov,
\emph{Double Inozemtsev limits of the quantum DELL system},
Phys. Lett. B \textbf{826} (2022), 136919.
\href{https://arxiv.org/abs/2110.02157}{arXiv:2110.02157}.

\DiamondBibRepGKV

\bibitem[GM]{OvalFourCorners} V.~Gorin and A.~W.~Marcus,
\emph{Crystallization of random matrix orbits},
Int. Math. Res. Not. IMRN \textbf{2020} (2020), no.~3, 883--913.
\href{https://doi.org/10.1093/imrn/rny052}{doi:10.1093/imrn/rny052}.

\bibitem[GN]{GN} A.~Grekov and N.~Nekrasov, \emph{Elliptic Calogero--Moser system, crossed and folded instantons, and bilinear identities}. \href{https://arxiv.org/abs/2310.04571}{arXiv:2310.04571}.

\bibitem[GNR]{GNRHilbert} A.~Gorsky, N.~Nekrasov and V.~Rubtsov,
\emph{Hilbert schemes, separated variables, and D-branes},
Comm. Math. Phys. \textbf{222} (2001), 299--318.
\href{https://arxiv.org/abs/hep-th/9901089}{arXiv:hep-th/9901089}.

\bibitem[Gr]{LaumonGrekov} A.~Grekov,
\emph{Classical elliptic integrable systems from the moduli space of instantons}, preprint (2024).
\href{https://arxiv.org/abs/2412.00912}{arXiv:2412.00912}.

\DiamondBibLowGS

\bibitem[Gu]{GulbrandsenKummer} M.~G.~Gulbrandsen,
\emph{Lagrangian fibrations on generalized Kummer varieties},
Bull. Soc. Math. France \textbf{135} (2007), no.~2, 283--298.
\href{https://doi.org/10.24033/bsmf.2535}{doi:10.24033/bsmf.2535}.

\DiamondBibLowGuay

\bibitem[GW1]{IntroGWBoundary} D.~Gaiotto and E.~Witten,
\emph{Supersymmetric boundary conditions in $\mathcal N=4$ super Yang--Mills theory},
J. Stat. Phys. \textbf{135} (2009), 789--855.
\href{https://arxiv.org/abs/0804.2902}{arXiv:0804.2902}.

\bibitem[GW2]{IntroGW} D.~Gaiotto and E.~Witten,
\emph{$S$-duality of boundary conditions in $\mathcal N=4$ super Yang--Mills theory},
Adv. Theor. Math. Phys. \textbf{13} (2009), 721--896.
\href{https://arxiv.org/abs/0807.3720}{arXiv:0807.3720}.

\bibitem[GZ1]{GZ} A.~Grekov and A.~Zotov, \emph{Characteristic determinant and Manakov triple for the double elliptic integrable system}. \href{https://arxiv.org/abs/2010.08077}{arXiv:2010.08077}.

\bibitem[GZ2]{DualCMGZ} A.~Grekov and A.~Zotov,
\emph{On Cherednik and Nazarov--Sklyanin large $N$ limit construction for integrable many-body systems with elliptic dependence on momenta},
J. High Energy Phys. 12 (2021), 062.
\href{https://arxiv.org/abs/2102.06853}{arXiv:2102.06853}.

\bibitem[GZZ]{IntroGZZ}
A.~Gorsky, A.~Zabrodin and A.~Zotov, \emph{Spectrum of quantum transfer matrices via classical many-body systems}, J. High Energy Phys. \textbf{2014} (2014), no.~1, article 070.
\href{https://arxiv.org/abs/1310.6958}{arXiv:1310.6958}.

\bibitem[H]{HasegawaRS} K.~Hasegawa,
\emph{Ruijsenaars' commuting difference operators as commuting transfer matrices},
Comm. Math. Phys. \textbf{187} (1997), 289--325.
\href{https://arxiv.org/abs/q-alg/9512029}{arXiv:q-alg/9512029}.

\bibitem[Ha]{RepCMHartwig} J.~T.~Hartwig,
\emph{The elliptic $GL(n)$ dynamical quantum group as an $\mathfrak h$-Hopf algebroid}.
\href{https://arxiv.org/abs/0803.3815}{arXiv:0803.3815}.

\bibitem[Har]{MirrorHarnad} J.~Harnad,
\emph{Dual isomonodromic deformations and moment maps to loop algebras},
Comm. Math. Phys. \textbf{166} (1994).
\href{https://arxiv.org/abs/hep-th/9301076}{arXiv:hep-th/9301076}.

\DiamondParHM

\bibitem[HO]{MirrorHO} G.~J.~Heckman and E.~M.~Opdam,
\emph{Root systems and hypergeometric functions. I},
Compositio Math. \textbf{64} (1987), 329--352.
\href{https://www.numdam.org/item/CM_1987__64_3_329_0/}{Journal article}.

\bibitem[HSY]{HSY} B.-Y.~Hou, R.~Sasaki and W.-L.~Yang,
\emph{Algebraic Bethe ansatz for the elliptic quantum group $E_{\tau,\eta}(sl_n)$ and its applications}, Nucl. Phys. B \textbf{663} (2003), 467--486. \href{https://arxiv.org/abs/hep-th/0303077}{arXiv:hep-th/0303077}.

\bibitem[HSZ]{WilsonHSZ} Y.~Hatsuda, A.~Sciarappa and S.~Zakany,
\emph{Exact quantization conditions for the elliptic Ruijsenaars-Schneider model},
J. High Energy Phys. 11 (2018), 118. \href{https://arxiv.org/abs/1809.10294}{arXiv:1809.10294}.

\bibitem[HW]{IntroHW} A.~Hanany and E.~Witten,
\emph{Type IIB superstrings, BPS monopoles, and three-dimensional gauge dynamics},
Nucl. Phys. B \textbf{492} (1997), 152--190.
\href{https://arxiv.org/abs/hep-th/9611230}{arXiv:hep-th/9611230}.

\bibitem[IS]{MirrorIS} K.~Intriligator and N.~Seiberg,
\emph{Mirror symmetry in three dimensional gauge theories},
Phys. Lett. B \textbf{387} (1996), 513--519.
\href{https://arxiv.org/abs/hep-th/9607207}{arXiv:hep-th/9607207}.

\bibitem[K1]{QLowADHM} P.~Koroteev,
\emph{$A$-type quiver varieties and ADHM moduli spaces},
Comm. Math. Phys. \textbf{381} (2021), 175--207.
\href{https://arxiv.org/abs/1805.00986}{arXiv:1805.00986}.

\bibitem[K2]{IntroReview}
P.~Koroteev, \emph{Quantum geometry, integrability, and opers}, contribution to Elliptic Integrable Systems and Representation Theory, Tokyo, 2023.
\href{https://arxiv.org/abs/2312.17500}{arXiv:2312.17500}.

\bibitem[K3]{QOverviewGLSM} P.~Koroteev, \emph{Quantum $K$-theory and integrability}.
\href{https://arxiv.org/abs/2412.19570}{arXiv:2412.19570}.

\bibitem[K4]{QOverviewCycles} P.~Koroteev,
\emph{Bethe cycles, Frobenius identities, and quantum/classical duality}.
\href{https://arxiv.org/abs/2610.36975}{arXiv:2610.36975}.

\bibitem[K5]{Diamond} P.~Koroteev, \emph{The Diamond}, diagram and conventions. \url{https://math.berkeley.edu/~pkoroteev/diamond.html}.

\bibitem[K6]{CompleteFlagDwork} P.~Koroteev,
\emph{Calogero--Moser polynomial approximations and Dwork congruences for complete flags},
preprint (2026).
\href{https://arxiv.org/abs/2611.02417}{arXiv:2611.02417}.

\bibitem[KaNo]{KajiharaNoumi} Y.~Kajihara and M.~Noumi,
\emph{Multiple elliptic hypergeometric series. An approach from the Cauchy determinant},
Indag. Math. (N.S.) \textbf{14} (2003), 395--421.
\href{https://arxiv.org/abs/math/0306219}{arXiv:math/0306219}.

\bibitem[Kim]{WilsonKim} H.-C.~Kim, \emph{Line defects and 5d instanton partition functions},
J. High Energy Phys. 03 (2016), 199. \href{https://arxiv.org/abs/1601.06841}{arXiv:1601.06841}.

\bibitem[KiP]{WilsonKPell} T.~Kimura and V.~Pestun,
\emph{Quiver elliptic W-algebras}, Lett. Math. Phys. \textbf{108}
(2018), 1383--1405. \href{https://arxiv.org/abs/1608.04651}{arXiv:1608.04651}.

\DiamondBibLowKir

\bibitem[KKS]{MirrorKKS} D.~Kazhdan, B.~Kostant and S.~Sternberg,
\emph{Hamiltonian group actions and dynamical systems of Calogero type},
Comm. Pure Appl. Math. \textbf{31} (1978), 481--507.
\href{https://doi.org/10.1002/cpa.3160310405}{Journal article}.

\bibitem[KLWZ]{KLWZ} I.~Krichever, O.~Lipan, P.~Wiegmann and A.~Zabrodin,
\emph{Quantum integrable systems and elliptic solutions of classical discrete nonlinear equations}, Comm. Math. Phys. \textbf{188} (1997), 267--304. \href{https://arxiv.org/abs/hep-th/9604080}{arXiv:hep-th/9604080}.

\bibitem[KNST]{LowKNST} S.~Kakei, M.~Nishizawa, Y.~Saito and Y.~Takeyama,
\emph{The Rational qKZ Equation and Shifted Non-Symmetric Jack Polynomials},
SIGMA \textbf{5} (2009), 010, 12 pp.
\href{https://arxiv.org/abs/0810.2581}{arXiv:0810.2581}.

\bibitem[KN]{Oval7KN} R.~Kodera and H.~Nakajima,
\emph{Quantized Coulomb branches of Jordan quiver gauge theories and
cyclotomic rational Cherednik algebras},
in \emph{String-Math 2016}, Proc. Sympos. Pure Math. \textbf{98} (2018), 49--78.
\href{https://arxiv.org/abs/1608.00875}{arXiv:1608.00875}.

\DiamondBibRepKO

\bibitem[KoNS]{MirrorKNS} Y.~Komori, M.~Noumi and J.~Shiraishi,
\emph{Kernel functions for difference operators of Ruijsenaars type and their applications},
SIGMA \textbf{5} (2009), 054.
\href{https://arxiv.org/abs/0812.0279}{arXiv:0812.0279}.

\bibitem[KPSZ]{IntroKPSZ}
P.~Koroteev, P.~P.~Pushkar, A.~Smirnov and A.~M.~Zeitlin, \emph{Quantum $K$-theory of quiver varieties and many-body systems}, Selecta Math. (N.S.) \textbf{27} (2021), article 87.
\href{https://arxiv.org/abs/1705.10419}{arXiv:1705.10419}.

\bibitem[Kr]{IntroKrichever}
I.~M.~Krichever, \emph{Elliptic solutions of the Kadomtsev--Petviashvili equation and integrable systems of particles}, Funct. Anal. Appl. \textbf{14} (1980), 282--290.
\href{https://www.math.columbia.edu/department/krichever/pdfs/1980-1984/1980-ESOTKSEAISOP0.pdf}{Author's copy}.

\bibitem[KrZ]{KricheverZabrodinRS} I.~Krichever and A.~Zabrodin, \emph{Spin generalization of the Ruijsenaars--Schneider model, non-abelian 2D Toda chain and representations of Sklyanin algebra}. \href{https://arxiv.org/abs/hep-th/9505039}{arXiv:hep-th/9505039}.

\bibitem[KS1]{KS} P.~Koroteev and S.~Shakirov, \emph{The quantum DELL system},
Lett. Math. Phys. \textbf{110} (2020), 969--999.
Revised conventions and equation numbering in
\href{https://arxiv.org/abs/1906.10354v3}{arXiv:1906.10354v3} (2026).

\bibitem[KS2]{QOverviewRoots} P.~Koroteev and A.~Smirnov,
\emph{On the quantum $K$-theory of quiver varieties at roots of unity},
Int. Math. Res. Not. IMRN (2026), no.~14, rnag153.
\href{https://arxiv.org/abs/2412.19383}{arXiv:2412.19383}.

\bibitem[KSc]{WilsonKSc} P.~Koroteev and A.~Sciarappa,
\emph{Quantum hydrodynamics from large-$n$ supersymmetric gauge theories}.
\href{https://arxiv.org/abs/1510.00972}{arXiv:1510.00972}.

\bibitem[KSZ]{IntroKSZ}
P.~Koroteev, D.~S.~Sage and A.~M.~Zeitlin, \emph{$(SL(N),q)$-opers, the $q$-Langlands correspondence, and quantum/classical duality}, Comm. Math. Phys. \textbf{381} (2021), 641--672.
\href{https://arxiv.org/abs/1811.09937}{arXiv:1811.09937}.

\bibitem[KT]{KurokiTakebe} G.~Kuroki and T.~Takebe,
\emph{Wess--Zumino--Witten model on elliptic curves at the critical level}, J. Phys. A \textbf{34} (2001), 2403--2414. \href{https://arxiv.org/abs/math/0005138}{arXiv:math/0005138}.

\bibitem[KZ1]{KZell} P.~Koroteev and A.~M.~Zeitlin,
\emph{Elliptic $q$-Opers, Theta $QQ$-Systems, and the Dual Elliptic Ruijsenaars Model},
unpublished manuscript, November 3, 2026, Proposition~4.2, p.~9.
Private Diamond archive, \nolinkurl{elliptic-q-opers.pdf}
(\texttt{1153f3e52d38}). The file identifiers in this bibliography are
SHA-256 prefixes. The private index \nolinkurl{ancillary/SOURCE-NOTES.md}
gives the archive paths and full hashes.

\bibitem[KZ2]{IntroQKZ}
P.~Koroteev and A.~M.~Zeitlin, \emph{$q$KZ/tRS duality via quantum $K$-theoretic counts}, Math. Res. Lett. \textbf{28} (2021), 435--470.
\href{https://arxiv.org/abs/1802.04463}{arXiv:1802.04463}.

\bibitem[KZ3]{IntroKZMirror} P.~Koroteev and A.~M.~Zeitlin,
\emph{3d mirror symmetry for instanton moduli spaces},
Comm. Math. Phys. \textbf{403} (2023), 1005--1068.
\href{https://arxiv.org/abs/2105.00588}{arXiv:2105.00588}.

\bibitem[KZ4]{Zoo} P.~Koroteev and A.~M.~Zeitlin, \emph{The Zoo of Opers and Dualities}, Int. Math. Res. Not. (2024), 6850--6878. \href{https://arxiv.org/abs/2208.08031}{arXiv:2208.08031}.

\bibitem[KZ5]{KZrank} P.~Koroteev and A.~M.~Zeitlin,
\emph{Elliptic $\mathrm{SL}_2$ Opers, Zero Weight, and the Dynamical Bethe Ansatz},
two unpublished drafts in the private Diamond archive.
The automorphism calculation is Lemma~2.5, p.~6, of the November 9, 2026
draft \nolinkurl{elliptic-opers-sl2-v6.pdf} (\texttt{3b0a618cdf13}).
The November 23 revision of the November 8 draft retained its v5 label.
All other citations refer to that revision,
\nolinkurl{elliptic-opers-sl2-v5.tex} (\texttt{7b69deae92c6}),
especially \S\S2--4, 6, 8 and 11.

\bibitem[L1]{QEllLang} E.~Langmann, \emph{Explicit solution of the (quantum) elliptic Calogero--Sutherland model}, Ann. Henri Poincar\'e \textbf{15} (2014), 755--791. \href{https://arxiv.org/abs/math-ph/0401029}{arXiv:math-ph/0401029}.

\bibitem[L2]{MirrorLangmannKernel} E.~Langmann,
\emph{Remarkable identities related to the (quantum) elliptic Calogero-Sutherland model},
J. Math. Phys. \textbf{47} (2006), 022101.
\href{https://arxiv.org/abs/math-ph/0406061}{arXiv:math-ph/0406061}.

\DiamondBibLowLiu

\bibitem[LNS1]{LaumonNS} E.~Langmann, M.~Noumi and J.~Shiraishi,
\emph{Basic properties of non-stationary Ruijsenaars functions}, SIGMA \textbf{16} (2020), 105.
\href{https://arxiv.org/abs/2006.07171}{arXiv:2006.07171}.

\bibitem[LNS2]{QEllLNS} E.~Langmann, M.~Noumi and J.~Shiraishi, \emph{Construction of eigenfunctions for the elliptic Ruijsenaars difference operators}. \href{https://arxiv.org/abs/2012.05664}{arXiv:2012.05664}.

\DiamondBibLowLusztig

\bibitem[LZZ]{RepCMLZZ} C.~Lenart, G.~Zhao and C.~Zhong,
\emph{Elliptic classes via the periodic Hecke module and its Langlands dual}.
\href{https://arxiv.org/abs/2309.09140}{arXiv:2309.09140}.

\bibitem[M1]{QLowMac} I.~G.~Macdonald, \emph{Orthogonal polynomials associated with
root systems}, S\'em. Lothar. Combin. \textbf{45} (2000), Art.~B45a.
\href{https://www.mat.univie.ac.at/~slc/wpapers/s45macdonald.html}{Journal article}.

\bibitem[M2]{Mar} A.~Marshakov, \emph{Duality in integrable systems and generating functions for new Hamiltonians}. \href{https://arxiv.org/abs/hep-th/9912124}{arXiv:hep-th/9912124}.

\bibitem[M3]{IntroITEP} A.~Mironov, \emph{Seiberg--Witten theory and duality in integrable systems}, lectures for the XXXIV PNPI Winter School (2000).
\href{https://arxiv.org/abs/hep-th/0011093}{arXiv:hep-th/0011093}.

\HistMoser

\bibitem[M5]{MacdonaldBook} I.~G.~Macdonald,
\emph{Symmetric functions and Hall polynomials}, second ed.,
Oxford Mathematical Monographs, Clarendon Press, Oxford, 1995.
\href{https://doi.org/10.1093/oso/9780198534891.001.0001}{Publisher's edition}.

\bibitem[M6]{MaierLame} R.~S.~Maier,
\emph{Lam\'e polynomials, hyperelliptic reductions and Lam\'e band structure},
Philos. Trans. Roy. Soc. A \textbf{366} (2008), 1115--1153.
\href{https://arxiv.org/abs/math-ph/0309005}{arXiv:math-ph/0309005}.

\DiamondBibRepMi

\bibitem[MM]{QUpMM} A.~Mironov and A.~Morozov,
\emph{On the status of DELL systems}, Nuclear Phys. B \textbf{999} (2024), 116448.
\href{https://arxiv.org/abs/2309.06403}{arXiv:2309.06403}.

\bibitem[MMPZ1]{EllipticTriad} A.~Mironov, A.~Morozov, A.~Popolitov and Z.~Zakirova,
\emph{Elliptic triad}, Phys. Lett. B \textbf{865} (2025), 139467.
\href{https://arxiv.org/abs/2412.19588}{arXiv:2412.19588}.

\bibitem[MMPZ2]{DELLTriads} A.~Mironov, A.~Morozov, A.~Popolitov and Z.~Zakirova,
\emph{Diamond of triads}, JETP Lett. \textbf{121} (2025), 752--758.
\href{https://arxiv.org/abs/2503.07592}{arXiv:2503.07592}.

\bibitem[MMRZZ1]{MirrorMMRZZxxx} A.~Mironov, A.~Morozov, B.~Runov, Y.~Zenkevich and A.~Zotov,
\emph{Spectral duality between Heisenberg chain and Gaudin model},
Lett. Math. Phys. \textbf{103} (2013), 299--329.
\href{https://arxiv.org/abs/1206.6349}{arXiv:1206.6349}.

\bibitem[MMRZZ2]{MirrorMMRZZxxz} A.~Mironov, A.~Morozov, B.~Runov, Y.~Zenkevich and A.~Zotov,
\emph{Spectral dualities in XXZ spin chains and five dimensional gauge theories},
J. High Energy Phys. 12 (2013), 034.
\href{https://arxiv.org/abs/1307.1502}{arXiv:1307.1502}.

\bibitem[MMZ1]{IntroMMZSpectral} A.~Mironov, A.~Morozov and Y.~Zenkevich, \emph{Spectral duality in elliptic systems, six-dimensional gauge theories and topological strings}, J. High Energy Phys. 05 (2016), 121.
\href{https://arxiv.org/abs/1603.00304}{arXiv:1603.00304}.

\bibitem[MMZ2]{QUpMMZ} A.~Mironov, A.~Morozov and Y.~Zenkevich,
\emph{Duality in elliptic Ruijsenaars system and elliptic symmetric functions},
Eur. Phys. J. C \textbf{81} (2021), 461.
\href{https://arxiv.org/abs/2103.02508}{arXiv:2103.02508}.

\bibitem[MO]{IntroMO}
D.~Maulik and A.~Okounkov, \emph{Quantum groups and quantum cohomology}, Ast\'erisque \textbf{408}, Soci\'et\'e Math\'ematique de France, Paris, 2019.
\href{https://arxiv.org/abs/1211.1287}{arXiv:1211.1287}.

\bibitem[MTV1]{MirrorMTVRational} E.~Mukhin, V.~Tarasov and A.~Varchenko,
\emph{Bispectral and $(\mathfrak{gl}_N,\mathfrak{gl}_M)$ dualities},
Funct. Anal. Other Math. \textbf{1} (2006), 47--69.
\href{https://arxiv.org/abs/math/0510364}{arXiv:math/0510364}.

\bibitem[MTV2]{MirrorMTV} E.~Mukhin, V.~Tarasov and A.~Varchenko,
\emph{Bispectral and $(\mathfrak{gl}_N,\mathfrak{gl}_M)$ dualities,
discrete versus differential}, Adv. Math. \textbf{218} (2008), 216--265.
\href{https://arxiv.org/abs/math/0605172}{arXiv:math/0605172}.

\DiamondBibRepMu

\DiamondParMuk

\bibitem[N1]{QLowNegut} A.~Negu\c{t},
\emph{Laumon spaces and the Calogero--Sutherland integrable system},
Invent. Math. \textbf{178} (2009), 299--331.
\href{https://arxiv.org/abs/0811.4454}{arXiv:0811.4454}.

\bibitem[N2]{QEllNegut} A.~Negu\c{t}, \emph{Affine Laumon spaces and integrable systems}. \href{https://arxiv.org/abs/1112.1756}{arXiv:1112.1756}.

\bibitem[N3]{LaumonVerma} A.~Negu\c{t},
\emph{Affine Laumon spaces and a conjecture of Kuznetsov}, Ann. Sci. \'Ec. Norm. Sup\'er. (4) \textbf{55} (2022), 739--789.
\href{https://arxiv.org/abs/1811.01011}{arXiv:1811.01011}.

\bibitem[N4]{IntroNekrasov}
N.~Nekrasov, \emph{Holomorphic bundles and many-body systems}, Comm. Math. Phys. \textbf{180} (1996), 587--604.
\href{https://arxiv.org/abs/hep-th/9503157}{arXiv:hep-th/9503157}.

\DiamondBibRepN

\bibitem[NaS]{NazarovSklyanin} M.~L.~Nazarov and E.~K.~Sklyanin,
\emph{Sekiguchi--Debiard operators at infinity},
Comm. Math. Phys. \textbf{324} (2013), 831--849.
\href{https://arxiv.org/abs/1212.2781}{arXiv:1212.2781}.

\bibitem[NoS]{NoumiShiraishi} M.~Noumi and J.~Shiraishi,
\emph{A direct approach to the bispectral problem for the Ruijsenaars--Macdonald $q$-difference operators}, preprint (2012).
\href{https://arxiv.org/abs/1206.5364}{arXiv:1206.5364}.

\bibitem[NoSa]{WilsonNoumiSano} M.~Noumi and A.~Sano,
\emph{An infinite family of higher-order difference operators that commute with Ruijsenaars operators of type $A$}.
\href{https://arxiv.org/abs/2012.03135}{arXiv:2012.03135}.

\bibitem[NPS]{NPSFourier} N.~Nekrasov, V.~Pestun and S.~Shatashvili, \emph{Quantum geometry and quiver gauge theories}. \href{https://arxiv.org/abs/1312.6689}{arXiv:1312.6689}.

\bibitem[NRK]{NRK} F.~W.~Nijhoff, O.~Ragnisco and V.~B.~Kuznetsov,
\emph{Integrable time-discretisation of the Ruijsenaars--Schneider model}, Comm. Math. Phys. \textbf{176} (1996), 681--700. \href{https://arxiv.org/abs/hep-th/9412170}{arXiv:hep-th/9412170}.

\bibitem[NS]{IntroGauge}
N.~A.~Nekrasov and S.~L.~Shatashvili, \emph{Supersymmetric vacua and Bethe ansatz}, Nuclear Phys. B Proc. Suppl. \textbf{192--193} (2009), 91--112.
\href{https://arxiv.org/abs/0901.4744}{arXiv:0901.4744}.

\DiamondBibRepNSS

\bibitem[NT]{NT} G.~Niccoli and V.~Terras,
\emph{The 8-vertex model with quasi-periodic boundary conditions},
J. Phys. A \textbf{49} (2016), 075003.
\href{https://arxiv.org/abs/1508.03230}{arXiv:1508.03230}.

\bibitem[O1]{IntroOblomkov}
A.~Oblomkov, \emph{Double affine Hecke algebras and Calogero--Moser spaces}, Represent. Theory \textbf{8} (2004), 243--266.
\href{https://arxiv.org/abs/math/0303190}{arXiv:math/0303190}.

\bibitem[O2]{QEllOshima} T.~Oshima,
\emph{Completely Integrable Systems Associated with Classical Root Systems},
\href{https://doi.org/10.3842/SIGMA.2007.061}{SIGMA \textbf{3} (2007), 061}.

\bibitem[OBE1]{ArchiveECM}
\emph{Opers, Bethe equations, and elliptic Calogero--Moser. The two elliptic Calogero--Moser corners},
unpublished manuscript, November 26, 2026, 38~pp., \S8 and
Appendix~A, especially Proposition~A.1, p.~33.
Private Diamond archive, \nolinkurl{ecm-sl2-oper-duality.pdf}
(\texttt{870f85af19d6}).

\bibitem[OBE2]{StandaloneECM}
\emph{Opers, Bethe equations, and elliptic Calogero--Moser. The two elliptic Calogero--Moser corners},
two unpublished drafts in the private Diamond archive.
The Floquet correspondence is Theorem~7.2, pp.~17--19, of the 24-page
draft dated November 24, 2026, \nolinkurl{ecm-sl2-oper-duality.pdf}
(\texttt{5592491c5b71}). The November 27 source
\nolinkurl{ecm-sl2-oper-duality.tex} (\texttt{26234a88bac5})
gives the same result in \S8 under \texttt{thm:four-quantum}.
See also \S\S5, 9 and Appendix~B.

\DiamondBibRepO

\bibitem[OP1]{HistOPClassical}
M.~A.~Olshanetsky and A.~M.~Perelomov,
\emph{Completely integrable classical systems connected with semisimple Lie algebras},
Lett. Math. Phys. \textbf{1} (1976), 187--193.
\href{https://doi.org/10.1007/BF00417602}{doi:10.1007/BF00417602}.

\DiamondBibLowOpdam

\bibitem[OP2]{HistOPHamiltonians}
M.~A.~Olshanetsky and A.~M.~Perelomov,
\emph{Completely integrable Hamiltonian systems connected with semisimple Lie algebras},
Invent. Math. \textbf{37} (1976), 93--108.
\href{https://doi.org/10.1007/BF01418964}{doi:10.1007/BF01418964}.

\DiamondBibLowOpLectures

\bibitem[OP3]{HistOPFlat}
M.~A.~Olshanetsky and A.~M.~Perelomov,
\emph{Geodesic flows on symmetric spaces of zero curvature and explicit solution of the generalized Calogero model for the classical case},
Funct. Anal. Appl. \textbf{10} (1976), 237--239.
\href{https://doi.org/10.1007/BF01075536}{doi:10.1007/BF01075536}. \href{https://www.mathnet.ru/eng/faa2181}{Math-Net.Ru}.

\bibitem[OP4]{HistOPTrig}
M.~A.~Olshanetsky and A.~M.~Perelomov,
\emph{Explicit solutions of some completely integrable Hamiltonian systems},
Funct. Anal. Appl. \textbf{11} (1977), 66--68.
\href{https://doi.org/10.1007/BF01135541}{doi:10.1007/BF01135541}. \href{https://www.mathnet.ru/eng/faa2054}{Math-Net.Ru}.

\bibitem[OP5]{HistOPQuantum}
M.~A.~Olshanetsky and A.~M.~Perelomov,
\emph{Quantum completely integrable systems connected with semi-simple Lie algebras},
Lett. Math. Phys. \textbf{2} (1977), 7--13.
\href{https://doi.org/10.1007/BF00420664}{doi:10.1007/BF00420664}.

\bibitem[OP6]{HistOPRadial}
M.~A.~Olshanetsky and A.~M.~Perelomov,
\emph{Quantum systems related to root systems, and radial parts of Laplace operators},
Funct. Anal. Appl. \textbf{12} (1978), 121--128.
\href{https://doi.org/10.1007/BF01076255}{doi:10.1007/BF01076255}. \href{https://arxiv.org/abs/math-ph/0203031}{\mbox{arXiv:math-ph/0203031}}.

\bibitem[OP7]{HistOPClassicalReview}
M.~A.~Olshanetsky and A.~M.~Perelomov,
\emph{Classical integrable finite-dimensional systems related to Lie algebras},
Phys. Rep. \textbf{71} (1981), 313--400.
\href{https://doi.org/10.1016/0370-1573(81)90023-5}{doi:10.1016/0370-1573(81)90023-5}.

\bibitem[OP8]{HistOPQuantumReview}
M.~A.~Olshanetsky and A.~M.~Perelomov,
\emph{Quantum integrable systems related to Lie algebras},
Phys. Rep. \textbf{94} (1983), 313--404.
\href{https://doi.org/10.1016/0370-1573(83)90018-2}{doi:10.1016/0370-1573(83)90018-2}.

\bibitem[OS]{LaumonWall} R.~Ohkawa and J.~Shiraishi,
\emph{$K$-theoretic wall-crossing formulas and multiple basic hypergeometric series}, J. Algebra \textbf{677} (2025), 516--584.
\href{https://arxiv.org/abs/2402.04571}{arXiv:2402.04571}.

\DiamondParPen

\DiamondParTalk

\DiamondBibRepPol

\bibitem[Pr]{MirrorPraagman} C.~Praagman,
\emph{Fundamental solutions for meromorphic linear difference equations in the complex plane, and related problems},
J. Reine Angew. Math. \textbf{369} (1986), 101--109.
\href{https://doi.org/10.1515/crll.1986.369.101}{Journal article}.

\bibitem[PSZ]{IntroPSZ} P.~P.~Pushkar, A.~V.~Smirnov and A.~M.~Zeitlin,
\emph{Baxter $Q$-operator from quantum $K$-theory},
Adv. Math. \textbf{360} (2020), 106919.
\href{https://arxiv.org/abs/1612.08723}{arXiv:1612.08723}.

\bibitem[R1]{QLowRosler} M.~R\"osler,
\emph{Positivity of Dunkl's intertwining operator},
Duke Math. J. \textbf{98} (1999), 445--463.
\href{https://arxiv.org/abs/q-alg/9710029}{arXiv:q-alg/9710029}.

\bibitem[R2]{QEllRuij} S.~N.~M.~Ruijsenaars, \emph{Complete integrability of relativistic Calogero--Moser systems and elliptic function identities}, Comm. Math. Phys. \textbf{110} (1987), 191--213. \href{https://doi.org/10.1007/BF01207363}{doi:10.1007/BF01207363}.

\HistRuijIII

\bibitem[R4]{RoslerSurvey} M.~R\"osler,
\emph{Dunkl operators: theory and applications}, in
\emph{Orthogonal polynomials and special functions}, Lecture Notes in Math.
\textbf{1817}, Springer, Berlin, 2003, 93--135.
\href{https://arxiv.org/abs/math/0210366}{arXiv:math/0210366}.

\bibitem[R5]{RoslerBessel} M.~R\"osler,
\emph{Riesz distributions and Laplace transform in the Dunkl setting of type $A$},
J. Funct. Anal. \textbf{278} (2020), 108506.
\href{https://arxiv.org/abs/1905.09493}{arXiv:1905.09493}.

\DiamondBibRepR

\HistRS

\bibitem[Ros]{RepCMRos} H.~Rosengren,
\emph{Duality and self-duality for dynamical quantum groups}.
\href{https://arxiv.org/abs/math/0107225}{arXiv:math/0107225}.

\bibitem[RSd]{RepCMFrob} H.~Rosengren and M.~Schlosser,
\emph{Elliptic determinant evaluations and the Macdonald identities for affine root systems}.
\href{https://mat.univie.ac.at/~schlosse/pdf/determinants-new.pdf}{Author's copy}.

\bibitem[RSVZ]{MirrorRSVZ} R.~Rim\'anyi, A.~Smirnov, A.~Varchenko and Z.~Zhou,
\emph{Three-dimensional mirror self-symmetry of the cotangent bundle of the full flag variety},
SIGMA \textbf{15} (2019), 093.
\href{https://arxiv.org/abs/1906.00134}{arXiv:1906.00134}.

\bibitem[RTV]{LaumonRTV} R.~Rim\'anyi, V.~Tarasov and A.~Varchenko,
\emph{Elliptic and $K$-theoretic stable envelopes and Newton polytopes}, Selecta Math. (N.S.) \textbf{25} (2019), article 16.
\href{https://arxiv.org/abs/1705.09344}{arXiv:1705.09344}.

\bibitem[Ru]{MirrorRuijI} S.~N.~M.~Ruijsenaars,
\emph{Action-angle maps and scattering theory for some finite-dimensional
integrable systems. I. The pure soliton case},
Comm. Math. Phys. \textbf{115} (1988), 127--165.
\href{https://ir.cwi.nl/pub/2452}{Author's copy}.

\bibitem[RV]{RoslerVoitLimit} M.~R\"osler and M.~Voit,
\emph{Positivity of Dunkl's intertwining operator via the trigonometric setting},
Int. Math. Res. Not. (2004), no.~63, 3379--3389.
\href{https://doi.org/10.1155/S1073792804141901}{doi:10.1155/S1073792804141901}.

\bibitem[Ry]{IntroRybnikov} L.~Rybnikov,
\emph{A Proof of the Gaudin Bethe Ansatz Conjecture},
Int. Math. Res. Not. (2020), no.~22, 8766--8785.
\href{https://arxiv.org/abs/1608.04625}{arXiv:1608.04625}.

\bibitem[S1]{QEllShiraishi} J.~Shiraishi, \emph{Affine screening operators, affine Laumon spaces and conjectures concerning non-stationary Ruijsenaars functions}, J. Integrable Syst. \textbf{4} (2019), xyz010. \href{https://arxiv.org/abs/1903.07495}{arXiv:1903.07495}.

\bibitem[S2]{QLowJack} R.~P.~Stanley,
\emph{Some combinatorial properties of Jack symmetric functions},
Adv. Math. \textbf{77} (1989), 76--115.
\href{https://math.mit.edu/~rstan/pubs/pubfiles/73.pdf}{Author's copy}.

\HistSuth

\DiamondBibRepS

\bibitem[Sh]{LaumonShen} C.~Shen,
\emph{Affine Laumon space and contragredient dual Verma module of $U_q(\widehat{\mathfrak{gl}}_n)$}, preprint (2024).
\href{https://arxiv.org/abs/2402.08613}{arXiv:2402.08613}.

\bibitem[Sil]{Rep46Silverman} J.~H.~Silverman,
\emph{Advanced Topics in the Arithmetic of Elliptic Curves},
Graduate Texts in Mathematics~\textbf{151}, Springer, New York, 1994.

\bibitem[Spr]{RepCMSprang} J.~Sprang,
\emph{Eisenstein-Kronecker series via the Poincar\'e bundle}.
\href{https://arxiv.org/abs/1801.05677}{arXiv:1801.05677}.

\bibitem[Stacks]{RepCMStacks} The Stacks Project Authors,
\emph{The Stacks Project}, Completion along a closed subspace,
\href{https://stacks.math.columbia.edu/tag/0GXT}{Tag 0GXT}.

\bibitem[ST]{SklyaninTakebeXYZGaudin} E.~K.~Sklyanin and T.~Takebe,
\emph{Algebraic Bethe ansatz for the XYZ Gaudin model},
Phys. Lett. A \textbf{219} (1996), 217--225.
\href{https://arxiv.org/abs/q-alg/9601028}{arXiv:q-alg/9601028}.

\bibitem[Sun1]{OvalFourSun} Y.~Sun,
\emph{A new integral formula for Heckman-Opdam hypergeometric functions},
Adv. Math. \textbf{289} (2016), 1157--1204.
\href{https://arxiv.org/abs/1406.3772}{arXiv:1406.3772}.

\bibitem[Sun2]{MirrorSunTrace} Y.~Sun,
\emph{Traces of intertwiners for quantum affine algebras and difference
equations (after Etingof-Schiffmann-Varchenko)} (2016).
\href{https://arxiv.org/abs/1609.09038}{arXiv:1609.09038}.

\DiamondBibLowSuzuki

\DiamondBibLowSuzukiCyl

\bibitem[SV1]{AtlasSV} O.~Schiffmann and E.~Vasserot,
\emph{The elliptic Hall algebra, Cherednik Hecke algebras and Macdonald polynomials},
Compos. Math. \textbf{147} (2011), 188--234.
\href{https://arxiv.org/abs/0802.4001}{arXiv:0802.4001}.

\bibitem[SV2]{Oval7SV} O.~Schiffmann and E.~Vasserot,
\emph{Cherednik algebras, $W$-algebras and the equivariant cohomology of the
moduli space of instantons on $\mathbb A^2$},
Publ. Math. Inst. Hautes \'Etudes Sci. \textbf{118} (2013), 213--342.
\href{https://arxiv.org/abs/1202.2756}{arXiv:1202.2756}.

\DiamondBibRepSV

\DiamondParSWW

\bibitem[T1]{LaumonTsy} A.~Tsymbaliuk,
\emph{Quantum affine Gelfand--Tsetlin bases and quantum toroidal algebra via $K$-theory of affine Laumon spaces}, Selecta Math. (N.S.) \textbf{16} (2010), 173--200.
\href{https://arxiv.org/abs/0903.0917}{arXiv:0903.0917}.

\bibitem[T2]{AtlasTsy} A.~Tsymbaliuk,
\emph{The affine Yangian of $\mathfrak{gl}_1$ revisited},
Adv. Math. \textbf{304} (2017), 583--645.
\href{https://arxiv.org/abs/1404.5240}{arXiv:1404.5240}.

\bibitem[TEQ]{Limit}
\emph{The trigonometric limit of the eCM quantum spectral curve},
unpublished note, November 24, 2026, under
\emph{Comparison with the XXX oper}. Private Diamond archive,
\nolinkurl{ecm-trigonometric-limit.md} (\texttt{8fa84ad94831}).

\bibitem[TLY]{MirrorTLY} V.~Toledano Laredo and Y.~Yang,
\emph{The elliptic Casimir connection of a simple Lie algebra} (2018).
\href{https://arxiv.org/abs/1805.12261}{arXiv:1805.12261}.

\bibitem[TV]{TV} D.~Thompson and A.~Varchenko, \emph{Dynamical elliptic Bethe algebra, KZB eigenfunctions, and theta-polynomials}. \href{https://arxiv.org/abs/1810.09001}{arXiv:1810.09001}.

\bibitem[TWB]{Signed}
\emph{Two-site elliptic Baxter data and the eRS Bloch descent},
unpublished addendum, November 27, 2026, \S3, p.~3.
Private Diamond archive, \nolinkurl{oval23-bloch-descent.pdf}
(\texttt{caa5a07d0130}).

\DiamondBibLowVas

\bibitem[vDE]{QLowDE} J.~F.~van Diejen and E.~Emsiz,
\emph{Difference equation for the Heckman--Opdam hypergeometric function
and its confluent Whittaker limit}, Adv. Math. \textbf{285} (2015), 1225--1240.
\href{https://arxiv.org/abs/1411.0463}{arXiv:1411.0463}.

\bibitem[vDG]{MirrorBoundedRS} J.~F.~van Diejen and T.~G\"orbe,
\emph{Elliptic Ruijsenaars difference operators on bounded partitions},
Int. Math. Res. Not. IMRN (2022), no.~24, 19335--19353.
\href{https://arxiv.org/abs/2106.06512}{arXiv:2106.06512}.

\DiamondBibLowVVSchur

\DiamondBibLowVVFlag

\HistWilson

\HistYY

\bibitem[YZ]{LaumonYZ} Y.~Yang and G.~Zhao,
\emph{Quiver varieties and elliptic quantum groups}, preprint (2017).
\href{https://arxiv.org/abs/1708.01418}{arXiv:1708.01418}.

\bibitem[Z]{DELLSpiral} Y.~Zenkevich,
\emph{Spiralling branes, affine $qq$-characters and elliptic integrable systems}.
\href{https://arxiv.org/abs/2412.20926}{arXiv:2412.20926}.

\bibitem[Zh]{ZhangBaxter} H.~Zhang,
\emph{Elliptic quantum groups and Baxter relations}, Algebra Number Theory \textbf{12} (2018), 599--647. \href{https://arxiv.org/abs/1706.07574}{arXiv:1706.07574}.

\DiamondBibRepZhu

\bibitem[Zot]{ZotovKS2026} A.~Zotov,
\emph{Classical integrability of the Koroteev--Shakirov system with elliptic dependence on momenta and trigonometric or rational dependence on coordinates}, preprint (2026).
\href{https://arxiv.org/abs/2612.04237}{arXiv:2612.04237}.

\DiamondBibRepZZ

\end{thebibliography}
